\documentclass[11pt,a4paper]{article}
\usepackage[T1]{fontenc}
\usepackage{lmodern,amsmath,amssymb,amsthm,mathtools}
\usepackage{dsfont,mathrsfs}

\usepackage{nicefrac}
\usepackage[paperwidth=220mm,paperheight=335mm,margin=26mm]{geometry}
\usepackage{microtype,enumitem,xcolor,fancyhdr,graphicx}
\usepackage[most]{tcolorbox}
\usepackage[sort,nocompress]{cite}
\usepackage[colorlinks=true,linkcolor=blue!40!black,
 citecolor=blue!40!black,urlcolor=blue!40!black]{hyperref}
\usepackage[capitalise,nameinlink,noabbrev]{cleveref}

\ExplSyntaxOn

\seq_new:N \g_cflist_loaded
\seq_new:N \g_cflist_pending

\NewDocumentCommand{\cfadd} { m } {
  \seq_if_in:NnF \g_cflist_loaded { #1 } {
    \seq_if_in:NnF \g_cflist_pending { #1 } {
      \seq_gput_right:Nn \g_cflist_pending { #1 }
    }
  }
}

\NewDocumentCommand{\cfconsiderloaded} { m } {
  \seq_gput_right:Nn \g_cflist_loaded {#1}
}

\NewDocumentCommand{\cfremove} { m } {
  \seq_gremove_all:Nn \g_cflist_pending { #1 }
}

\NewDocumentCommand{\cfload} { o } {
  \seq_if_empty:NTF \g_cflist_pending {
    \IfValueTF{#1}{\ignorespaces}{\unskip}
  } {
    (cf.\ \cref{\seq_use:Nn \g_cflist_pending {,}})\IfValueTF{#1}{#1~}{\unskip}
    \seq_gconcat:NNN \g_cflist_loaded \g_cflist_loaded \g_cflist_pending
    \seq_gclear:N \g_cflist_pending
    \IfValueT{#1}{\ignorespaces}
  }
}

\NewDocumentCommand{\cfclear} {} {
  \seq_gclear:N \g_cflist_loaded
  \seq_gclear:N \g_cflist_pending
}

\NewDocumentCommand{\cfout} { o } {
  \seq_if_empty:NTF \g_cflist_pending {\unskip\IfValueT{#1}{\ignorespaces}} {
    (cf.\ \cref{\seq_use:Nn \g_cflist_pending {,}})\IfValueTF{#1}{#1~}{\unskip}
    \seq_gclear:N \g_cflist_pending
    \IfValueT{#1}{\ignorespaces}
  }
}

\NewDocumentCommand{\ifnocf} { m } {
  \seq_if_empty:NT \g_cflist_pending { #1 }
}

\ExplSyntaxOff

\ExplSyntaxOn

\bool_new:N \g_noteobserve

\NewDocumentCommand{\setnote}{}{
  \bool_gset_true:N \g_noteobserve
}

\NewDocumentCommand{\setobserve}{}{
  \bool_gset_false:N \g_noteobserve
}

\NewDocumentCommand{\nobs}{ o }{
  \IfValueT{#1}{
    \str_if_eq:noTF {note} {#1} {
      \bool_gset_true:N \g_noteobserve
    } {
      \str_if_eq:noTF {Note} {#1} {
        \bool_gset_true:N \g_noteobserve
      } {
        \bool_gset_false:N \g_noteobserve
      }
    }
  }
  \bool_if:nTF { \g_noteobserve } {
    \bool_gset_false:N \g_noteobserve
    note
  } {
    \bool_gset_true:N \g_noteobserve
    observe
  }
  \IfValueF{#1}{~}
}

\NewDocumentCommand{\Nobs}{ o }{
  \IfValueT{#1}{
    \str_if_eq:noTF {note} {#1} {
      \bool_gset_true:N \g_noteobserve
    } {
      \str_if_eq:noTF {Note} {#1} {
        \bool_gset_true:N \g_noteobserve
      } {
        \bool_gset_false:N \g_noteobserve
      }
    }
  }
  \bool_if:nTF { \g_noteobserve } {
    \bool_gset_false:N \g_noteobserve
    Note
  } {
    \bool_gset_true:N \g_noteobserve
    Observe
  }
  \IfValueF{#1}{~}
}

\ExplSyntaxOff

\ExplSyntaxOn

\bool_new:N \g_hencetherefore

\NewDocumentCommand{\hence}{ o }{
  \IfValueT{#1}{
    \str_if_eq:noTF {hence} {#1} {
      \bool_gset_true:N \g_hencetherefore
    } {
      \str_if_eq:noTF {Hence} {#1} {
        \bool_gset_true:N \g_hencetherefore
      } {
        \bool_gset_false:N \g_hencetherefore
      }
    }
  }
  \bool_if:nTF { \g_hencetherefore } {
    \bool_gset_false:N \g_hencetherefore
    hence
  } {
    \bool_gset_true:N \g_hencetherefore
    therefore
  }
  \IfValueF{#1}{~}
}

\NewDocumentCommand{\Hence}{ o }{
  \IfValueT{#1}{
    \str_if_eq:noTF {hence} {#1} {
      \bool_gset_true:N \g_hencetherefore
    } {
      \str_if_eq:noTF {Hence} {#1} {
        \bool_gset_true:N \g_hencetherefore
      } {
        \bool_gset_false:N \g_hencetherefore
      }
    }
  }
  \bool_if:nTF { \g_hencetherefore } {
    \bool_gset_false:N \g_hencetherefore
    Hence,~we~obtain
  } {
    \bool_gset_true:N \g_hencetherefore
    Therefore,~we~obtain
  }
  \IfValueF{#1}{~}
}

\ExplSyntaxOff

\ExplSyntaxOn

\int_new:N \g_furthermore

\NewDocumentCommand{\Moreover}{ o o }{
  \IfValueT{#1}{
    \str_case:nn {#1} {
      {Next} {\int_gset:Nn {\g_furthermore} {0}}
      {Furthermore} {\int_gset:Nn {\g_furthermore} {1}}
      {Moreover} {\int_gset:Nn {\g_furthermore} {2}}
      {In~addition} {\int_gset:Nn {\g_furthermore} {3}}
      {note} {\bool_gset_true:N \g_noteobserve}
      {observe} {\bool_gset_false:N \g_noteobserve}
    }
    \IfValueT{#2}{
      \str_case:nn {#2} {
        {Next} {\int_gset:Nn {\g_furthermore} {0}}
        {Furthermore} {\int_gset:Nn {\g_furthermore} {1}}
        {Moreover} {\int_gset:Nn {\g_furthermore} {2}}
        {In~addition} {\int_gset:Nn {\g_furthermore} {3}}
        {note} {\bool_gset_true:N \g_noteobserve}
        {observe} {\bool_gset_false:N \g_noteobserve}
      }
    }
  }
  \int_case:nn { \int_mod:nn {\g_furthermore} {4} } {
    { 0 } { Next~\nobs that}
    { 1 } { Furthermore,~\nobs that}
    { 2 } { Moreover,~\nobs that}
    { 3 } { In~addition,~\nobs that}
  }
  \int_incr:N \g_furthermore
  \peek_charcode:NTF , {  } { ~ }
}

\ExplSyntaxOff

\ExplSyntaxOn

\seq_const_from_clist:Nn \g_prove_mru {
  establish,
  demonstrate,
  prove,
  show,
  imply,
  ensure
}

\prop_new:N \l__verbs
\prop_put:Nnn \l__verbs {show} {shows}
\prop_put:Nnn \l__verbs {imply} {implies}
\prop_put:Nnn \l__verbs {demonstrate} {demonstrates}
\prop_put:Nnn \l__verbs {prove} {proves}
\prop_put:Nnn \l__verbs {establish} {establishes}
\prop_put:Nnn \l__verbs {ensure} {ensures}
\prop_put:Nnn \l__verbs {assure} {assures}

\tl_new:N \g_wordtmp
\seq_new:N \l_mytmps

\cs_generate_variant:Nn \str_if_in:nnTF { nVTF }
\cs_generate_variant:Nn \str_if_in:nnTF { xVTF }

\NewDocumentCommand{\prove}{ o }{
  \IfValueTF{#1}{
    \seq_clear:N \l_mytmps
    \seq_map_inline:Nn \g_prove_mru {
      \str_if_eq:nnTF {##1} {ensure} {
        \str_set:Nn \l_temps {n}
      } {
        \str_set:Nx \l_temps {\str_head_ignore_spaces:n {##1}}
      }
      \str_if_in:xVTF {#1} \l_temps {
        \seq_put_right:Nn \l_mytmps {##1}
      } { }
    }
    \seq_get_right:NN \l_mytmps \g_wordtmp
  } {
    \seq_get_right:NN \g_prove_mru \g_wordtmp
  }
  \tl_use:N \g_wordtmp
  \IfValueTF{#1}{}{~}
  \seq_gput_left:NV \g_prove_mru \g_wordtmp
  \seq_gremove_duplicates:N \g_prove_mru
}

\NewDocumentCommand{\proves}{ o }{
  \IfValueTF{#1}{
    \seq_clear:N \l_mytmps
    \seq_map_inline:Nn \g_prove_mru {
      \str_if_eq:nnTF {##1} {ensure} {
        \str_set:Nn \l_temps {n}
      } {
        \str_set:Nx \l_temps {\str_head_ignore_spaces:n {##1}}
      }
      \str_if_in:xVTF {#1} \l_temps {
        \seq_put_right:Nn \l_mytmps {##1}
      } { }
    }
    \seq_get_right:NN \l_mytmps \g_wordtmp
  } {
    \seq_get_right:NN \g_prove_mru \g_wordtmp
  }
  \str_set:NV \l_tmpa_str \g_wordtmp
  \prop_get:NVN \l__verbs \l_tmpa_str \l_tmpa_tl
  \tl_use:N \l_tmpa_tl
  \IfValueTF{#1}{}{~}
  \seq_gput_left:NV \g_prove_mru \g_wordtmp
  \seq_gremove_duplicates:N \g_prove_mru
}

\ExplSyntaxOff

\ExplSyntaxOn

\newcommand{\llabel}[1]{\savelabel{#1}\label{\loc.#1}\ignorespaces}

\clist_new:N \l_localreflist
\clist_new:N \l_reflist

\NewDocumentCommand{\lref} { m } {
  \clist_set:No \l_localreflist {#1}
  \clist_clear:N \l_reflist
  \clist_map_inline:Nn \l_localreflist { \clist_put_right:Nn \l_reflist {\loc.##1} }
  \cref{\l_reflist}
}

\NewDocumentCommand{\Lref} { m } {
  \clist_set:No \l_localreflist {#1}
  \clist_clear:N \l_reflist
  \clist_map_inline:Nn \l_localreflist { \clist_put_right:Nn \l_reflist {\loc.##1} }
  \Cref{\l_reflist}
}

\NewDocumentCommand{\itref}{ m m }{
  \clist_set:No \l_localreflist {#2}
  \clist_clear:N \l_reflist
  \clist_map_inline:Nn \l_localreflist { \clist_put_right:Nn \l_reflist {#1.##1} }
  \cref{\l_reflist}~in~\cref{#1}
}

\ExplSyntaxOff

\ExplSyntaxOn

\seq_new:N \l_enum_seq
\int_new:N \l_num_items

\bool_new:N \g_commaused_bool

\providecommand{\comma}{}

\cs_new:Nn \enum_it:nn {
  \int_case:nnF {\l_num_items - #1} {
    {0} {
      \renewcommand{\comma}{}
      #2\space
    }
    {1} {
      \bool_gset_false:N \g_commaused_bool
      \renewcommand{\comma}{,~\bool_gset_true:N \g_commaused_bool}
      #2
      \bool_if:NTF \g_commaused_bool {} {,~}
      and~
    }
  } {
    \bool_gset_false:N \g_commaused_bool
    \renewcommand{\comma}{,~\bool_gset_true:N \g_commaused_bool}
    #2
    \bool_if:NTF \g_commaused_bool {} {,~}
  }
}

\cs_new:Nn \enum_it_U:nn {
  \int_case:nnF {\l_num_items - #1} {
    {0} {
      \renewcommand{\comma}{}
      #2
      \space
    }
    {1} {
      \bool_gset_false:N \g_commaused_bool
      \renewcommand{\comma}{,~\bool_gset_true:N \g_commaused_bool}
      #2
      \bool_if:NTF \g_commaused_bool {} {,~}
      and~
    }
  } {
    \bool_gset_false:N \g_commaused_bool
    \renewcommand{\comma}{,~\bool_gset_true:N \g_commaused_bool}
    \int_compare:nTF {#1=1} {
      \text_titlecase_first:n {#2}
    } {
      #2
    }
    \bool_if:NTF \g_commaused_bool {} {,~}
  }
}

\cs_generate_variant:Nn \tl_if_eq:nnTF {onTF}

\cs_new:Nn \enum:nnnn {
  \seq_set_split:Nnn \l_enum_seq ; {#1}
  \seq_remove_all:Nn \l_enum_seq { }
  \seq_remove_all:Nn \l_enum_seq {#2}
  \int_set:Nn \l_num_items {\seq_count:N \l_enum_seq}
  \int_case:nnF {\l_num_items} {
    { 0 } { 0 }
    { 1 } {
      \IfBooleanTF{#4} {
        \tl_set:Nn \l_text_case_exclude_arg_tl {\cref}
        \bool_set_false:N \l_text_titlecase_check_letter_bool
        \text_titlecase_first:n {\seq_use:Nn \l_enum_seq {}}
      } {
        \seq_use:Nn \l_enum_seq {}
      }
      \space
      \tl_if_eq:onTF{#3}{-}{}{
        \bool_if:NTF \l_plural_bool {
          \prove[#3]~
        } {
          \proves[#3]~
        }
      }
    }
    { 2 } {
      \IfBooleanTF{#4} {
        \tl_set:Nn \l_text_case_exclude_arg_tl {\cref}
        \bool_set_false:N \l_text_titlecase_check_letter_bool
        \text_titlecase_first:n {\seq_item:Nn \l_enum_seq {1}}
        {} ~and~
        \seq_item:Nn \l_enum_seq {2}
      } {
        \seq_use:Nn \l_enum_seq {~and~}
      }
      \space
      \tl_if_eq:onTF{#3}{-}{}{
        \prove[#3]~
      }
    }
  } {
    \IfBooleanTF{#4} {
      \tl_set:Nn \l_text_case_exclude_arg_tl {\cref}
      \seq_indexed_map_function:NN \l_enum_seq \enum_it_U:nn
    } {
      \seq_indexed_map_function:NN \l_enum_seq \enum_it:nn
    }
    \tl_if_eq:onTF{#3}{-}{}{
      \prove[#3]~
    }
  }
}

\cs_generate_variant:Nn \enum:nnnn {nxnn}
\cs_generate_variant:Nn \enum:nnnn {nxxn}

\NewDocumentCommand{\enum}{O{} m O{-} s}{
  \IfBooleanTF{#4}{
    \enum:nxnn {#2} {#1} {sindep} \BooleanFalse
  } {
    \enum:nxxn {#2} {#1} {#3} \BooleanFalse
  }
}

\ExplSyntaxOff

\ExplSyntaxOn

\NewDocumentCommand{\dott}{}{\ifnocf{.}\space}

\bool_new:N \g_arg_start_bool
\bool_gset_true:N \g_arg_start_bool

\NewDocumentCommand{\startnewargseq}{}{\bool_gset_true:N \g_arg_start_bool \tl_set:Nn \g_label_tl {}}

\cs_generate_variant:Nn \seq_if_in:NnTF {NxTF}
\cs_generate_variant:Nn \seq_remove_all:Nn {Nx}

\int_new:N \l_random_int

\cs_generate_variant:Nn \tl_if_head_eq_catcode:nNTF {oNTF}
\cs_generate_variant:Nn \tl_if_head_eq_catcode:nNTF {VNTF}

\cs_generate_variant:Nn \tl_if_head_eq_catcode:nNTF {eNTF}
\cs_generate_variant:Nn \tl_log:n {o}
\cs_generate_variant:Nn \tl_log:n {f}
\cs_generate_variant:Nn \tl_log:n {x}
\cs_generate_variant:Nn \tl_log:n {e}

\cs_generate_variant:Nn \tl_if_in:nnTF {onTF}
\cs_generate_variant:Nn \tl_if_in:nnTF {nVTF}
\cs_generate_variant:Nn \tl_if_in:NnTF {NeTF}

\cs_generate_variant:Nn \tl_if_head_eq_meaning:nNTF {VNTF}

\seq_const_from_clist:Nn \g_arg_mru_this {
  Ahpr,
  Tapr,
  Ctapr,
  H
}

\seq_const_from_clist:Nn \g_arg_mru_nothis {
  Ia,
  Nwc,
  N,
  Itns,
  Fm,
  Itnswc,
  Mo
}

\seq_new:N \l_arg_seq
\tl_new:N \l_cons_tl
\tl_new:N \l_dummy_tl

\bool_new:N \l_insidearg_bool

\bool_new:N \g_firstargletter_bool

\sys_gset_rand_seed:n {0903}

\bool_new:N \l_plural_bool
\tl_new:N \l_arg_verbs_tl

\NewDocumentCommand{\argument}{mom}{
  \bool_set_false:N \l_plural_bool
  \tl_set:Nn \l_arg_verbs_tl {sindep}
  \keys_define:nn { benno/argument } {
    plural .value_forbidden:n = true,
    plural .code:n = {\bool_set_true:N \l_plural_bool},
    verbs .value_required:n = false,
    verbs .tl_set:N = \l_arg_verbs_tl,
  }
  \IfValueT{#2}{
    \keys_set:nn { benno/argument } {#2}
  }
  \bool_gset_true:N \l_insidearg_bool
  \seq_set_split:Nnn \l_arg_seq ; {#1}
  \seq_remove_all:Nn \l_arg_seq { }
  \tl_set:Nn \l_cons_tl {#3}
  \tl_trim_spaces:N \l_cons_tl
  \seq_if_in:NxTF \l_arg_seq {\lref{\g_label_tl}} {
    \seq_remove_all:Nx \l_arg_seq {\lref{\g_label_tl}}
    \seq_get_left:NNTF \l_arg_seq \l_dummy_tl {
      \tl_trim_spaces:N \l_dummy_tl
      \bool_gset_false:N \g_firstargletter_bool
      \tl_if_head_eq_catcode:nNTF \l_dummy_tl a {
        \bool_gset_true:N \g_firstargletter_bool
      } {
        \tl_if_head_eq_meaning:VNTF \l_dummy_tl {\cref} {
          \tl_set:Nx \l_tmpa_tl {\tl_tail:N \l_dummy_tl}
          \tl_set:Nx \l_tmpb_tl {\tl_head:N \l_tmpa_tl}
          \bool_gset_true:N \g_firstargletter_bool
          \tl_if_in:NeTF \l_tmpb_tl {lem\c_colon_str} {} {
            \tl_if_in:NeTF \l_tmpb_tl {thm\c_colon_str} {} {
              \tl_if_in:NeTF \l_tmpb_tl {prop\c_colon_str} {} {
                \tl_if_in:NeTF \l_tmpb_tl {cor\c_colon_str} {} {
                  \bool_gset_false:N \g_firstargletter_bool
                }
              }
            }
          }
        } {
        }
      }
      \bool_if:NTF \g_firstargletter_bool {
        \seq_set_eq:NN \l_tmpa_seq \g_arg_mru_this
        \seq_remove_all:Nn \l_tmpa_seq {H}
        \seq_get_right:NN \l_tmpa_seq \l_tmpa_tl
        \int_case:nnF {\seq_count:N \l_arg_seq} {
          {1} {
            \str_case:VnF {\l_tmpa_tl} {
              {Ahpr} {
                \seq_gput_left:Nn \g_arg_mru_this {Ahpr}
                \seq_gremove_duplicates:N \g_arg_mru_this
                \enum:nxnn {#1} {\lref{\g_label_tl}} {-} {\BooleanTrue}
                \hence~
                \bool_if:NTF \l_plural_bool {
                  \prove[\l_arg_verbs_tl]~\ignorespaces #3
                } {
                  \proves[\l_arg_verbs_tl]~\ignorespaces #3
                }
              }
              {Tapr} {
                \seq_gput_left:Nn \g_arg_mru_this {Tapr}
                \seq_gremove_duplicates:N \g_arg_mru_this
                \enum[\lref{\g_label_tl}]{
                  This;
                  #1
                }[\l_arg_verbs_tl]\ignorespaces #3
              }
              {Ctapr} {
                \seq_gput_left:Nn \g_arg_mru_this {Ctapr}
                \seq_gremove_duplicates:N \g_arg_mru_this
                Combining~
                \enum[\lref{\g_label_tl}]{
                  this;
                  #1
                } \proves[\l_arg_verbs_tl]~\ignorespaces #3
              }
            } {}
          }
        } {
          \str_case:VnF {\l_tmpa_tl} {
            {Ahpr} {
              \seq_gput_left:Nn \g_arg_mru_this {Ahpr}
              \seq_gremove_duplicates:N \g_arg_mru_this
              \enum:nxnn {#1} {\lref{\g_label_tl}} {-} {\BooleanTrue}
              \hence~
              \prove[\l_arg_verbs_tl]~\ignorespaces #3
            }
            {Tapr} {
              \seq_gput_left:Nn \g_arg_mru_this {Tapr}
              \seq_gremove_duplicates:N \g_arg_mru_this
              \enum[\lref{\g_label_tl}]{
                This;
                #1
              }[\l_arg_verbs_tl]\ignorespaces #3
            }
            {Ctapr} {
              \int_case:nn {\int_rand:nn {0} {1}} {
                {0} {
                  \seq_gput_left:Nn \g_arg_mru_this {Ctapr}
                  \seq_gremove_duplicates:N \g_arg_mru_this
                  Combining~
                  \enum[\lref{\g_label_tl}]{
                    this;
                    #1
                  } \proves[\l_arg_verbs_tl]~\ignorespaces #3
                }
                {1} {
                  \seq_gput_left:Nn \g_arg_mru_this {Ctapr}
                  \seq_gremove_duplicates:N \g_arg_mru_this
                  Combining~
                  \enum:nxnn {#1} {\lref{\g_label_tl}} {-} {\BooleanFalse}
                  \hence~
                  \proves[\l_arg_verbs_tl]~\ignorespaces #3
                }
              }
            }
          } {}
        }
      } {
        \seq_set_eq:NN \l_tmpa_seq \g_arg_mru_this
        \seq_remove_all:Nn \l_tmpa_seq {H}
        \seq_remove_all:Nn \l_tmpa_seq {Ahpr}
        \seq_get_right:NN \l_tmpa_seq \l_tmpa_tl
        \int_case:nnF {\seq_count:N \l_arg_seq} {
          {1} {
            \str_case:VnF {\l_tmpa_tl} {
              {Tapr} {
                \seq_gput_left:Nn \g_arg_mru_this {Tapr}
                \seq_gremove_duplicates:N \g_arg_mru_this
                \enum[\lref{\g_label_tl}]{
                  This;
                  #1
                }[\l_arg_verbs_tl]\ignorespaces #3
              }
              {Ctapr} {
                \seq_gput_left:Nn \g_arg_mru_this {Ctapr}
                \seq_gremove_duplicates:N \g_arg_mru_this
                Combining~
                \enum[\lref{\g_label_tl}]{
                  this;
                  #1
                } \proves[\l_arg_verbs_tl]~\ignorespaces #3
              }
            } {}
          }
        } {
          \str_case:VnF {\l_tmpa_tl} {
            {Tapr} {
              \seq_gput_left:Nn \g_arg_mru_this {Tapr}
              \seq_gremove_duplicates:N \g_arg_mru_this
              \enum[\lref{\g_label_tl}]{
                This;
                #1
              }[\l_arg_verbs_tl]\ignorespaces #3
            }
            {Ctapr} {
              \int_case:nn {\int_rand:nn {0} {1}} {
                {0} {
                  \seq_gput_left:Nn \g_arg_mru_this {Ctapr}
                  \seq_gremove_duplicates:N \g_arg_mru_this
                  Combining~
                  \enum[\lref{\g_label_tl}]{
                    this;
                    #1
                  } \proves[\l_arg_verbs_tl]~\ignorespaces #3
                }
                {1} {
                  \seq_gput_left:Nn \g_arg_mru_this {Ctapr}
                  \seq_gremove_duplicates:N \g_arg_mru_this
                  Combining~
                  \enum:nxnn {#1} {\lref{\g_label_tl}} {-} {\BooleanFalse}
                  \hence~
                  \proves[\l_arg_verbs_tl]~\ignorespaces #3
                }
              }
            }
          } {}
        }
      }
    } {
      \tl_if_head_eq_catcode:oNTF \l_cons_tl a {
        \seq_set_eq:NN \l_tmpa_seq \g_arg_mru_this
        \seq_remove_all:Nn \l_tmpa_seq {Ctapr}
        \seq_remove_all:Nn \l_tmpa_seq {Ahpr}
        \seq_get_right:NN \l_tmpa_seq \l_tmpa_tl
        \str_case:VnF {\l_tmpa_tl} {
          {H} {
            \seq_gput_left:Nn \g_arg_mru_this {H}
            \seq_gremove_duplicates:N \g_arg_mru_this
            Hence,~we~obtain~\ignorespaces #3
          }
          {Tapr} {
            \seq_gput_left:Nn \g_arg_mru_this {Tapr}
            \seq_gremove_duplicates:N \g_arg_mru_this
            This~\proves[\l_arg_verbs_tl]~\ignorespaces #3
          }
        } {}
      } {
        \seq_gput_left:Nn \g_arg_mru_this {Tapr}
        \seq_gremove_duplicates:N \g_arg_mru_this
        This~\proves[\l_arg_verbs_tl]~\ignorespaces #3
      }
    }
  } {
    \int_compare:nNnTF {\seq_count:N \l_arg_seq} = {0} {
      \bool_if:NTF \g_arg_start_bool {
        \Nobs\unskip
        #3
      } {
        \Moreover~
        #3
      }
    } {
      \bool_if:NTF \g_arg_start_bool {
        \Nobs~that~
        \enum{
          #1
        }[\l_arg_verbs_tl]\ignorespaces #3
      } {
        \int_compare:nNnTF {\seq_count:N \l_arg_seq} = {1} {
          \seq_set_eq:NN \l_tmpa_seq \g_arg_mru_nothis
          \seq_remove_all:Nn \l_tmpa_seq {Nwc}
          \seq_remove_all:Nn \l_tmpa_seq {Itnswc}
          \seq_get_right:NN \l_tmpa_seq \l_tmpa_tl
        } {
          \seq_get_right:NN \g_arg_mru_nothis \l_tmpa_tl
        }
        \str_case:VnF {\l_tmpa_tl} {
          {Mo} {
            \seq_gput_left:Nn \g_arg_mru_nothis {Mo}
            \seq_gremove_duplicates:N \g_arg_mru_nothis
            Moreover,~\nobs~that~
            \enum{
              #1
            }[\l_arg_verbs_tl]\ignorespaces #3
          }
          {Fm} {
            \seq_gput_left:Nn \g_arg_mru_nothis {Fm}
            \seq_gremove_duplicates:N \g_arg_mru_nothis
            Furthermore,~\nobs~that~
            \enum{
              #1
            }[\l_arg_verbs_tl]\ignorespaces #3
          }
          {Ia} {
            \seq_gput_left:Nn \g_arg_mru_nothis {Ia}
            \seq_gremove_duplicates:N \g_arg_mru_nothis
            In~addition,~\nobs~that~
            \enum{
              #1
            }[\l_arg_verbs_tl]\ignorespaces #3
          }
          {N} {
            \seq_gput_left:Nn \g_arg_mru_nothis {N}
            \seq_gremove_duplicates:N \g_arg_mru_nothis
            Next,~\nobs~that~
            \enum{
              #1
            }[\l_arg_verbs_tl]\ignorespaces #3
          }
          {Itns} {
            \seq_gput_left:Nn \g_arg_mru_nothis {Itnswc}
            \seq_gput_left:Nn \g_arg_mru_nothis {Itns}
            \seq_gremove_duplicates:N \g_arg_mru_nothis
            In~the~next~step~we~\nobs~that~
            \enum{
              #1
            }[\l_arg_verbs_tl]\ignorespaces #3
          }
          {Nwc} {
            \seq_gput_left:Nn \g_arg_mru_nothis {Nwc}
            \seq_gremove_duplicates:N \g_arg_mru_nothis
            Next~we~combine~
            \enum{
              #1
            }to~obtain~\ignorespaces #3
          }
          {Itnswc} {
            \seq_gput_left:Nn \g_arg_mru_nothis {Itns}
            \seq_gput_left:Nn \g_arg_mru_nothis {Itnswc}
            \seq_gremove_duplicates:N \g_arg_mru_nothis
            In~the~next~step~we~combine~
            \enum{
              #1
            }to~obtain~\ignorespaces #3
          }
        } {}
      }
    }
  }
  \bool_gset_false:N \g_arg_start_bool
  \bool_gset_false:N \l_insidearg_bool
  \cfload[.]%
}

\tl_new:N \g_label_tl
\tl_gset:Nn \g_label_tl { }

\NewDocumentCommand{\savelabel}{m}{
  \bool_if:NTF \l_insidearg_bool {
    \tl_gset:Nn \g_label_tl {#1}
  } {
    \tl_gset:Nn \g_label_tl { }
  }
}

\ExplSyntaxOff

\ExplSyntaxOn

\NewDocumentEnvironment {athm} {m m o} {
\str_if_eq:noTF {example} {#1} {
  \bool_gset_true:N \g_example_bool
} {
  \bool_gset_false:N \g_example_bool
}
\cfclear
\IfNoValueTF{#3}{
\begin{#1}\label[#1]{#2}\global\def\loc{#2}
}{
\begin{#1}[#3]\label[#1]{#2}\global\def\loc{#2}
}
}{
\end{#1}
}

\NewDocumentEnvironment {adef} {m} {
\begin{definition}\label{#1}\global\def\loc{#1}
}{
\end{definition}
}

\NewDocumentEnvironment{aproof} {} {
\bool_if:NTF \g_example_bool {
  \bool_gset_true:N \g_arg_start_bool
  \begin{proof}[Proof~for~\cref{\loc}]
} {
  \bool_gset_true:N \g_arg_start_bool
  \begin{proof}[Proof~of~\cref{\loc}]
}
\bool_gset_false:N \g_finishproof_bool
}{
\bool_if:NTF \g_finishproof_bool {}
{\finishproofthus}
\end{proof}
}

\NewDocumentCommand{\finishproofthus} {} {
  \bool_gset_true:N \g_finishproof_bool
  \bool_if:NTF \g_example_bool {
    The~proof~for~\cref{\loc}~is~thus~complete.
  } {
    The~proof~of~\cref{\loc}~is~thus~complete.
  }
}
\NewDocumentCommand{\finishproofthis} {} {
  \bool_gset_true:N \g_finishproof_bool
  \bool_if:NTF \g_example_bool {
    This~completes~the~proof~for~\cref{\loc}.
  } {
    This~completes~the~proof~of~\cref{\loc}.
  }
}

\ExplSyntaxOff

\usepackage{mleftright}

\ExplSyntaxOn

\cs_generate_variant:Nn \seq_set_split:Nnn { NnV }

\tl_new:N \l_content_tl
\tl_new:N \l_last_tl

\tl_new:N \l_eqn_type

\NewDocumentEnvironment{eqn}{ob}{
  \tl_set:Nn \l_tmpa_tl {#2}
  \tl_trim_spaces:N \l_tmpa_tl
  \tl_set:Nx \l_last_tl  { \tl_range:Nnn { \l_tmpa_tl } { -1 } { -1 } }
  \tl_if_in:nVTF {.,} \l_last_tl {
    \tl_set:Nx \l_content_tl  { \tl_range:Nnn { \l_tmpa_tl } { 1 }  { -2 } }
  } {
    \tl_set:NV \l_content_tl  { \l_tmpa_tl }
    \tl_set:Nn \l_last_tl {}
  }
  \tl_set:Nn \l_eqn_type {d}
  \keys_define:nn { benno/argument } {
    inline .value_forbidden:n = true,
    inline .code:n = {\tl_set:Nn \l_eqn_type {i}},
    i .value_forbidden:n = true,
    i .code:n = {\tl_set:Nn \l_eqn_type {i}},
    align .value_forbidden:n = true,
    align .code:n = {\tl_set:Nn \l_eqn_type {a}},
    a .value_forbidden:n = true,
    a .code:n = {\tl_set:Nn \l_eqn_type {a}},
    display .value_forbidden:n = true,
    display .code:n = {\tl_set:Nn \l_eqn_type {d}},
    d .value_forbidden:n = true,
    d .code:n = {\tl_set:Nn \l_eqn_type {d}},
    oneline .value_forbidden:n = true,
    oneline .code:n = {\tl_remove_all:Nn \l_content_tl {&}
                        \tl_remove_all:Nn \l_content_tl {\\}},
    autosize .value_forbidden:n = true,
    autosize .code:n = {
                        \tl_replace_all:Nnn \l_content_tl {\lvert}{\mleft\lvert}
                        \tl_replace_all:Nnn \l_content_tl {\rvert}{\mright\rvert}
                        \tl_replace_all:Nnn \l_content_tl {\lVert}{\mleft\lVert}
                        \tl_replace_all:Nnn \l_content_tl {\rVert}{\mright\rVert}
                        \tl_replace_all:Nnn \l_content_tl {\langle}{\mleft\langle}
                        \tl_replace_all:Nnn \l_content_tl {\rangle}{\mright\rangle}
                        \tl_replace_all:Nnn \l_content_tl {(|}{\mleft\lvert}
                        \tl_replace_all:Nnn \l_content_tl {|)}{\mright\rvert}
                        \tl_replace_all:Nnn \l_content_tl {(||}{\mleft\lVert}
                        \tl_replace_all:Nnn \l_content_tl {||)}{\mright\rVert}
                        \tl_replace_all:Nnn \l_content_tl {(<}{\mleft\langle}
                        \tl_replace_all:Nnn \l_content_tl {>)}{\mright\rangle}
                        \tl_replace_all:Nnn \l_content_tl {(}{\mleft(}
                        \tl_replace_all:Nnn \l_content_tl {)}{\mright)}
                        \tl_replace_all:Nnn \l_content_tl {[}{\mleft[}
                        \tl_replace_all:Nnn \l_content_tl {]}{\mright]}
                        \tl_replace_all:Nnn \l_content_tl {\{}{\mleft\{}
                        \tl_replace_all:Nnn \l_content_tl {\}}{\mright\}}
                        \tl_replace_all:Nnn \l_content_tl {\lceil}{\mleft\lceil}
                        \tl_replace_all:Nnn \l_content_tl {\rceil}{\mright\rceil}
                        \tl_replace_all:Nnn \l_content_tl {\lfloor}{\mleft\lfloor}
                        \tl_replace_all:Nnn \l_content_tl {\rfloor}{\mright\rfloor}
                        },
  }
  \IfValueT{#1}{
    \keys_set:nn { benno/argument } {#1}
  }
  \str_case:Vn \l_eqn_type {
    {i} {
      \math
      \l_content_tl
    }
    {a} {
      \equation
      \aligned
      \l_content_tl
    }
    {d} {
      \equation
      \l_content_tl
    }
  }
} {
  \str_case:Vn \l_eqn_type {
    {i} {
      \tl_if_eq:NnTF \l_last_tl {.} {
        \endmath \ifnocf{.}
      } {
        \l_last_tl\endmath
      }
    }
    {a} {
      \endaligned
      \endequation
    }
    {d} {
      \tl_if_eq:NnTF \l_last_tl {.} {
        \ifnocf{.}\endequation
      } {
        \l_last_tl\endequation
      }
    }
  }
}

\ExplSyntaxOff
\newcounter{savedequation}
\AddToHook{env/aproof/begin}{\ifnum\value{section}<2\relax\setcounter{savedequation}{\value{equation}}\setcounter{equation}{0}\else\ifnum\value{section}>7\relax\setcounter{savedequation}{\value{equation}}\setcounter{equation}{0}\fi\fi}
\AddToHook{env/aproof/end}{\ifnum\value{section}<2\relax\setcounter{equation}{\value{savedequation}}\else\ifnum\value{section}>7\relax\setcounter{equation}{\value{savedequation}}\fi\fi}
\makeatletter
\ExplSyntaxOn
\seq_new:N \g_abbrs
\prop_new:N \g_abbr_counts
\tl_new:N \l_abbr_count_tl
\NewDocumentCommand{\abbr}{m m O{#1} m m O{#4} m}{
 \expandafter\newcommand\csname#3\endcsname[1][]{
  \seq_if_in:NnTF \g_abbrs {#1} {
   \prop_get:NnN \g_abbr_counts {#1} \l_abbr_count_tl
   \prop_gput:Nnx \g_abbr_counts {#1} {\int_eval:n {\l_abbr_count_tl + 1}}
   \hyperref[#1]{#7}
  } {
   \seq_gput_left:Nn \g_abbrs {#1}
   \prop_gput:Nnn \g_abbr_counts {#1} {1}
   \expandafter\gdef\csname#1@def\endcsname{#2}
   \phantomsection\label{#1}
   \str_if_eq:nnTF{##1}{}{\emph{#2}}{\emph{##1}}~(\hyperref[#1]{#7})
  }
 }
 \expandafter\newcommand\csname#6\endcsname[1][]{
  \seq_if_in:NnTF \g_abbrs {#1} {
   \prop_get:NnN \g_abbr_counts {#1} \l_abbr_count_tl
   \prop_gput:Nnx \g_abbr_counts {#1} {\int_eval:n {\l_abbr_count_tl + 1}}
   \hyperref[#1]{#4}
  } {
   \expandafter\gdef\csname#1@def\endcsname{#5}
   \seq_gput_left:Nn \g_abbrs {#1}
   \prop_gput:Nnn \g_abbr_counts {#1} {1}
   \phantomsection\label{#1}
   \str_if_eq:nnTF{##1}{}{\emph{#5}}{\emph{##1}}~(\hyperref[#1]{#4})
  }
 }
}
\ExplSyntaxOff
\makeatother
\abbr{RVs}{random variables}{RV}{random variable}{RVs}
\abbr{PDEs}{partial differential equations}{PDE}{partial differential equation}{PDEs}
\abbr{CODs}{curses of dimensionality}{COD}{curse of dimensionality}{CODs}
\abbr{MCs}{Monte Carlo methods}{MC}{Monte Carlo}{MCs}
\abbr{MLPs}{multilevel Picard methods}{MLP}{multilevel Picard}{MLPs}
\abbr{EFPEs}{expectation-based fixed-point equations}{EFPE}{expectation-based fixed-point equation}{EFPEs}
\abbr{BSDEs}{backward stochastic differential equations}{BSDE}{backward stochastic differential equation}{BSDEs}
\abbr{HJBs}{Hamilton--Jacobi--Bellman equations}{HJB}{Hamilton--Jacobi--Bellman}{HJBs}
\abbr{SOCs}{stochastic optimal control problems}{SOC}{stochastic optimal control}{SOCs}
\abbr{DLs}{deep learning methods}{DL}{deep learning}{DLs}
\abbr{RLPs}{random level Picard methods}{RLP}{random level Picard}{RLPs}
\abbr{iid}{independent and identically distributed}{i.i.d}{independent and identically distributed}{i.i.d.}
\crefname{equation}{}{}\Crefname{equation}{}{}
\crefformat{equation}{(#2#1#3)}\Crefformat{equation}{(#2#1#3)}
\crefname{enumi}{item}{items}\Crefname{enumi}{item}{items}
\numberwithin{equation}{section}
\theoremstyle{plain}
\newtheorem{theorem}{Theorem}[section]

\newtheorem{definition}[theorem]{Definition}

\crefname{setting}{Setting}{Settings}\Crefname{setting}{Setting}{Settings}
\theoremstyle{remark}
\newcommand{\R}{\mathbb R}\newcommand{\N}{\mathbb N}\newcommand{\Z}{\mathbb Z}
\newcommand{\E}{\mathbb E}\newcommand{\Prob}{\mathbb P}
\newcommand{\eps}{\varepsilon}\newcommand{\dd}{\,\mathrm d}
\ExplSyntaxOn
\bool_new:N \g_forexample

\NewDocumentCommand{\eg}{ o }{
	\IfValueT{#1}{
		\str_if_eq:noTF {fe} {#1} {
			\bool_gset_true:N \g_forexample
		} {\bool_gset_false:N \g_forexample}
	}
	\bool_if:nTF { \g_forexample } {
		\bool_gset_false:N \g_forexample
		for~example
	}{
		\bool_gset_true:N \g_forexample
		for~instance
	}
}
\ExplSyntaxOff
\newcommand{\norm}[1]{\left\lVert#1\right\rVert}
\newcommand{\abs}[1]{\left|#1\right|}
\newcommand{\Lip}{\operatorname{Lip}}\newcommand{\op}{\mathrm{op}}
\newcommand{\clip}{\cfadd{def:analytic:clipping}\operatorname{clip}}
\newcommand{\coord}[2]{[#1]_{#2}}
\newcommand{\tail}[1]{\mathopen{[\![}#1\mathclose{]\!]}}
\newcommand{\PP}{\mathsf P}\newcommand{\JJ}{\mathsf J}
\DeclarePairedDelimiter{\hsabs}{\lvert}{\rvert}
\DeclarePairedDelimiter{\hsnorm}{\lVert}{\rVert}
\DeclarePairedDelimiter{\lpnorm}{\lVert}{\rVert}
\newcommand{\LpNorm}{\cfadd{def:analytic:norms}\lpnorm}
\newcommand{\supnorm}{\cfadd{def:analytic:norms}\hsnorm}
\newcommand{\operatornorm}{\cfadd{def:analytic:norms}\hsnorm}
\newcommand{\lipconstant}{\cfadd{def:analytic:norms}\Lip}
\DeclarePairedDelimiter{\hsinner}{\langle}{\rangle}
\DeclarePairedDelimiter{\hsbrackets}{[}{]}
\DeclarePairedDelimiter{\hsparen}{(}{)}
\DeclarePairedDelimiter{\hsset}{\lbrace}{\rbrace}
\DeclarePairedDelimiter{\hsceil}{\lceil}{\rceil}
\DeclarePairedDelimiter{\hsfloor}{\lfloor}{\rfloor}
\DeclarePairedDelimiter{\hsopenclosed}{(}{]}
\DeclarePairedDelimiter{\hsclosedopen}{[}{)}
\NewDocumentCommand{\grad}{o m d()}{%
 \IfNoValueTF{#3}{\nabla\IfValueT{#1}{_{#1}}#2}%
 {(\nabla\IfValueT{#1}{_{#1}}#2)(#3)}%
}
\NewDocumentCommand{\Hess}{m d()}{%
 \IfNoValueTF{#2}{\operatorname{Hess}#1}{(\operatorname{Hess}#1)(#2)}%
}
\newcommand{\heatP}{\cfadd{def:analytic:heat-h}\PP}
\newcommand{\heatJ}{\cfadd{def:analytic:potential-h}\JJ}
\newcommand{\tupleconcat}{\cfadd{def:tuple:concatenation}\frown}
\newcommand{\programspace}{\cfadd{def:cost:register}\operatorname{Prog}}
\newcommand{\programruns}{\cfadd{def:cost:register}\operatorname{Run}}
\newcommand{\programoutput}{\cfadd{def:cost:register}\operatorname{Out}}
\newcommand{\programcalls}{\cfadd{def:cost:register}\operatorname{Calls}}
\newcommand{\programcost}{\cfadd{def:cost:register}\operatorname{Cost}}
\newcommand{\registermodel}{\cfadd{def:cost:register}\operatorname{Register}}
\newcommand{\registerrun}{\cfadd{def:cost:register}\operatorname{RunInput}}
\newcommand{\work}{\operatorname{Work}}
\newcommand{\mildsolution}{\cfadd{def:analytic:mild-h}mild}
\newcommand{\glift}[1]{Z_{#1}}
\newcommand{\picv}[3]{v_{#1}^{#2,#3}}\newcommand{\picV}[3]{\mathcal V_{#1}^{#2,#3}}
\title{Polynomial tractability through nonlinear Monte Carlo:\\
Gradient dependent semilinear heat equations\\
can be solved without the curse of dimensionality}
\author{Thomas Beretti$^{1}$, Thang Do$^{2}$, Alberto Fernández-Hernández$^{3}$,\\ Arnulf Jentzen$^{4,5}$, and Benno Kuckuck$^{6}$
	\bigskip
	\\
	\small{$^1$ e-mail: \texttt{thomasberetti@outlook.com}}
	\smallskip
	\\
	\small{$^2$ School of Data Science, The Chinese University of Hong Kong, Shenzhen}
	\vspace{-0.1cm}\\
	\small{(CUHK-Shenzhen), China, e-mail: \texttt{minhthangdo@link.cuhk.edu.cn}}
	\smallskip
	\\
  	\small{$^3$ Department of Computer Engineering, Universitat Politècnica de València, }
	\vspace{-0.1cm}\\
	\small{Spain, e-mail: \texttt{a.fernandez@upv.es}}
	\smallskip
	\\
	\small{$^4$ School of Data Science, The Chinese University of Hong Kong, Shenzhen}
	\vspace{-0.1cm}\\
	\small{(CUHK-Shenzhen), China, e-mail: \texttt{ajentzen@cuhk.edu.cn}}
	\smallskip
	\\
	\small{$^5$ Applied Mathematics: Institute for Analysis and Numerics, Faculty of Mathematics and}
	\vspace{-0.1cm}\\
	\small{Computer Science, University of M{\"u}nster, Germany, e-mail: \texttt{ajentzen@uni-muenster.de}}
	\smallskip
	\\
	\small{$^6$ Applied Mathematics: Institute for Analysis and Numerics, Faculty of Mathematics and}
	\vspace{-0.1cm}\\
	\small{Computer Science, University of M{\"u}nster, Germany, e-mail: \texttt{bkuckuck@uni-muenster.de}}
	\smallskip
	\\
}
\hypersetup{pdftitle={Polynomial tractability through nonlinear Monte Carlo:
Gradient dependent semilinear heat equations can be solved without the curse of dimensionality},pdfauthor={Thomas Beretti, Thang Do, Alberto Fernández-Hernández, Arnulf Jentzen, Benno Kuckuck}}
\begin{document}
\maketitle
\begin{abstract}
It is one of the most challenging problems in applied mathematics to solve
high-dimensional partial differential equations (PDEs).
Standard deterministic PDE solvers (such as finite difference and finite
element methods) rely on spatial grids and, therefore, suffer from the curse
of dimensionality (COD) in the sense that the number of computational
operations grows at least exponentially in the PDE dimension
$d\in\N$ and solving
high-dimensional PDEs with such methods is computationally far too expensive.

Linear Kolmogorov PDEs enjoy Feynman--Kac stochastic
representations, through which they can be solved mesh free without the COD
by means of the Monte Carlo (MC) method. The MC method even shows that
the numerical solution of linear Kolmogorov
PDEs is a \emph{polynomially tractable} approximation problem in the sense that the
number of computational operations to achieve an approximation accuracy of
size $\eps>0$ grows at most polynomially $O(d^c\eps^{-c})$ in, both, the reciprocal $\eps^{-1}$ of the
prescribed approximation accuracy $\eps$ and the PDE dimension
$d$. This classical MC approach is, however,
restricted to linear Kolmogorov PDEs, where the Feynman--Kac stochastic
representation is available.

In the case of semilinear Kolmogorov PDEs with the PDE nonlinearities
depending not, or only very mildly, on the gradient of the PDE solution,
suitable nonlinear MC methods
had been proposed and shown to overcome the COD. Such semilinear PDEs with
gradient independent nonlinearities exclude, however, the important class
of Hamilton--Jacobi--Bellman (HJB) equations associated to stochastic optimal
control (SOC) problems. Numerical simulations for deep learning (DL) methods for
PDEs indicate for many examples that it is possible to solve
such PDEs without the COD but there is no proof that DL methods can avoid
the COD and it remains a fundamental open research problem whether
high-dimensional gradient dependent semilinear
PDEs can be solved in polynomial time.

In this work we address this problem by proposing and studying
a new class of nonlinear MC schemes, which we refer to as
random level Picard (RLP) methods, and by proving that RLP methods can solve semilinear heat
PDEs with gradient dependent nonlinearities -- covering classes of HJB
equations from SOC -- without the COD. By means of
the proposed RLP methods we even reveal that the numerical solution of such
PDEs is a \emph{polynomially tractable}
approximation problem $O(d^2\eps^{-7})$. All mathematical results of this work are formalized in {\sc Lean 4} using {\sc Mathlib}.
\end{abstract}
\clearpage
\setcounter{tocdepth}{2}\tableofcontents\clearpage

\section{Introduction}\label{sec:introduction}

It is one of the most challenging issues in applied mathematics to design
and study numerical methods that can approximate solutions of
high-dimensional \PDEs.
A key difficulty is that classical deterministic numerical schemes for
approximating solutions of \PDEs\ (such as finite difference and finite
element approximations~\cite{jovanovicsuli2014,thomee2006}) rely on mesh based discretizations of space and,
therefore, suffer from the so-called \COD\
(see, \eg, \cite[Section~5.16]{bellman1961}, \cite[Section~2]{novakritter1997},
and \cite[Preface, p.~viii]{nw2012}) in the sense that the number of computational
operations of the approximation method to compute an approximation with
accuracy $\eps\in(0,\infty)$ grows at least exponentially in the \PDE\
dimension $d\in\N=\{1,2,3,\ldots\}$.

For some classes of \PDEs, the \COD\ can be overcome by means of random
algorithms, that is, by means of \MC\ methods.
Specifically, solutions of linear Kolmogorov \PDEs\ admit explicit stochastic
representations due to the famous Feynman--Kac formula (cf.\ \cite[Corollary~4.17]{hhj2015}) and these explicit
stochastic representations can then be mesh free approximated with \MC\
methods such as the \MC\ Euler method (see, \eg, \cite[(2) and~(4)]{duffieglynn1995}
and \cite[Section~7.5.1]{grahamtalay2013}) as well as multilevel \MC\ methods
(see \cite{giles2008,heinrich1998,heinrichsindambiwe1999}
and, \eg, \cite{heinrich2001,creutzig2009,giles2015} and the references therein)
without suffering from the \COD.
Such \MC\ methods not only reveal that linear Kolmogorov \PDEs\ can be
solved without the \COD\ but they even demonstrate that the numerical
solution of such \PDEs\ is a \emph{polynomially tractable approximation problem}
(see, \eg, \cite[Chapter~4]{nw2008} and \cite[Chapter~17]{nw2010}) in the sense
that the number of computational operations needed to compute an
approximation with accuracy $\eps\in(0,\infty)$ grows at most polynomially
$O(d^c\eps^{-c})$ in, both, the reciprocal $\nicefrac{1}{\varepsilon}$ of
the prescribed approximation accuracy $\eps$ and the \PDE\ dimension
$d\in\N$, where $c\in(0,\infty)$ is a constant (cf., for example, \cite[Proposition~3.2]{hjs2025}).
This classical \MC\ approach is, however, restricted to \emph{linear} Kolmogorov \PDEs, where
explicit stochastic representations are available.

For certain nonlinear \PDEs\ there are also stochastic representations
that potentially open the door for \MC\ methods, such as implicit
representations based on the classical Feynman--Kac formula~\cite{hutzenthalerpohl2023},
representations through \BSDEs\ \cite{pardouxpeng1990,pardouxpeng1992,phamfk} (cf.\ \cite{benderdenk2007,gobetlemorwarin2005}), as well as representations through
branching-type diffusions \cite{henrylabordereetal2019} and related random evolutions
(cf., \eg, \cite{agarwalclaisse2020,henrylaborderetantouzi2014,npp,warin2017}).
The classical Feynman--Kac formula can also be applied to nonlinear Kolmogorov
\PDEs\ resulting in implicit stochastic representations in the form of
\EFPEs\ (cf., \eg, \cite{beckhutzenthalerjentzen2021,hk2020}).
A naive recursive \MC\ approach applied to such
implicit stochastic representations results, however, in approximations
with the computational operations growing at least exponentially in the
reciprocal $\nicefrac{1}{\eps}$ of the prescribed approximation accuracy
$\eps>0$ and solving \PDEs\ with such methods is computationally far too
expensive even in one-dimension $d=1$.
A more subtle approach to solve \EFPEs\ is the use of so-called \MLP\
methods \cite{hjknw2018,ehjk2021,ehjk2019} (2018).

\MLP\ methods are based on appropriate multilevel \MC\ approximations for
the Picard iterations for the \EFPE\ and they reveal that semilinear
Kolmogorov \PDEs\ with gradient-independent nonlinearities can be solved
without the \COD~\cite{hjknmlp,hnmlp}. \MLP\ methods even show that the numerical solution of
such \PDEs\ is a polynomially tractable approximation problem~\cite{hjkpmlp,nnmlp}. However,
\MLP\ methods are restricted to semilinear \PDEs\ with the \PDE\
nonlinearities depending on the \PDE\ solution but not, or only very
mildly, on the gradient of the \PDE\ solution \cite{hjk,nnw2025} and this class of
\PDEs\ excludes the important examples of \HJB\ equations associated to
\SOC\ problems \cite{flemingsoner2006,MR2533355}.
In the case of an example \HJB\ equation the work \cite{hn} even proves
that certain \MLP\ methods suffer from the \COD.

Since 2017, there have appeared also a number of works that solve
high-dimensional \PDEs\ by means of \DL\ approximation methods
\cite{hje2018,ehj2017,npp2024,bej2019,hpw2020,pwg2021,gpw2022,bbgjj2021,nr2021,hhlz2026,grs2026,ss2018,ey2018} (see, \eg, also the survey articles
\cite{ehj2022,bhjk2023,gpw2023}). The numerical simulations for \DL\ methods (cf.\ \cite{bbcjn2021,hskk2024,nswrandom}) usually
indicate that such methods are capable to solve high-dimensional \PDEs\
in polynomial time but, until today, there is no proof that shows that
such methods can avoid the \COD. Actually, the existing partial error
estimates (pure approximation errors) for \DL\ methods for high-dimensional
\PDEs\ build on classical \MC\ approximations in the case of linear
\PDEs\ \cite{ghjvw2023,bgj2020,jsw2021,gjs2022,rz2020,bs2023,ggjks2022,hjs2025,cr2023,drm2022} and \MLP\ approximations (nonlinear \MC) in the
case of semilinear \PDEs\ with gradient-independent nonlinearities
\cite{hjkn2020,chw2022,ajkkp2023,ajkp2024,ms2026} or nonlinearities depending only very mildly on the
gradient of the \PDE\ solution \cite{nn2025,nn2026resnets}.

It thus remained a fundamental open research problem whether semilinear
heat \PDEs\ with gradient-dependent Lipschitz nonlinearities can be
provably solved without the \COD. In this work we solve this problem by
proposing a new class of nonlinear \MC\ schemes, which we refer to as
\RLP\ methods, and by proving that \RLP\ methods can solve
high-dimensional semilinear heat \PDEs\ with gradient-dependent Lipschitz
nonlinearities without the \COD. In addition, by means
of the \RLP\ methods, we reveal that the numerical solution of such \PDEs\ is a polynomially
tractable approximation problem.

In \cref{thm:intro:picard} in
\hyperref[sec:intro:short]{Subsection~\ref*{sec:intro:short}} and in
\cref{thm:intro:explicit} in
\hyperref[sec:intro:long]{Subsection~\ref*{sec:intro:long}} below we
present an error and computational complexity analysis for one variant of
the proposed \RLP\ methods to outline the contribution of this work.
\Cref{thm:intro:picard} is a short version of \cref{thm:intro:explicit}
without explicitly specifying the proposed approximation algorithm.

\subsection{Computational complexity for random level Picard (RLP) approximations}\label{sec:intro:short}
In \cref{thm:intro:picard} we prove that the proposed \RLP\ approximations
can approximate the solution $u_d\colon[0,T]\times\R^d\to\R$ of the
semilinear heat \PDE\ in \cref{eq:intro:picard-pde} at the terminal time
with approximation accuracy $\eps\in(0,1]$ with at most
$O(d^2\eps^{-7})$ computational operations. By a computational operation
we mean an arithmetical operation (an addition, a subtraction, a
multiplication, or a division), a comparison, an evaluation of the
\PDE\ nonlinearity $F_d\colon\R\times\R^d\to\R$, an evaluation of the initial
value function $\R^d\ni x\mapsto u_d(0,x)\in\R$, a draw of a scalar
standard normal \RV, or a draw of a scalar on the interval $(0,1)$ uniformly distributed
\RV.

\begin{samepage}
\begin{tcolorbox}[colback=white!95!gray,
                  colframe=black,
                  boxrule=0.5pt,
                  sharp corners,
                  enhanced]
\begin{theorem}\label{thm:intro:picard}
Let $T,\kappa,L_0,L_1,\mathfrak{r}\in(0,\infty)$ satisfy
$\mathfrak{r}\ge1+e^{L_0T}(T+2)\kappa$,
for every $d\in\N$ let
$u_d\in C^{1,2}([0,T]\times\R^d,\R)$ be bounded and let
$F_d\in C^1(\R^{d+1},\R)$ satisfy
for\footnotemark{}\makeatletter
\xdef\introNormFootnoteNumber{\number\value{footnote}}%
\global\let\introNormFootnoteHref\Hy@footnote@currentHref
\makeatother{} all $i\in\{0,1\}$, $t\in[0,T]$, $x,y\in\R^d$, $v,w\in\R^{d+1}$
with $\max\{\abs v,\abs w\}\le2\mathfrak{r}$ that
\begin{equation}\label{eq:intro:picard-pde}
 \partial_tu_d(t,x)=\Delta_xu_d(t,x)
 +F_d\bigl(u_d(t,x),\nabla_xu_d(t,x)\bigr),\qquad
 |u_d(0,x)|+|F_d(0)|\le\kappa,
\end{equation}\begin{equation}\label{eq:intro:picard-data}
 \text{and}\qquad |u_d(0,x)-u_d(0,y)|+|\nabla^i F_d(v)-\nabla^i F_d(w)|
 \le\kappa|x-y|+L_i|v-w|,
\end{equation}let $(\Omega,\mathcal F,\Prob)$ be a probability space,
for every $d,n\in\N$, $x\in\R^d$ let
$U_n^x\colon\Omega\to\R$ be the \RLP\ approximation with $n$ steps
for \cref{eq:intro:picard-pde}--\cref{eq:intro:picard-data} at $x$
(see \cref{eq:explicit:output}--\cref{eq:explicit:guarantee} in \cref{thm:intro:explicit} below
for details), and for every $d,n\in\N$, $x\in\R^d$, $\omega\in\Omega$ let
$\mathcal{W}_n^x(\omega)\in\N$ be the number of computational
operations\footnotemark
to compute $U_n^x(\omega)$ (see \cref{cor:cost:autonomous-explicit.eq:cost:display-split:16,cor:cost:autonomous-explicit.eq:explicit:finite-work} in
\cref{sec:complexity} below for details).
Then there exist $c\in\R$ and a non-increasing $N\colon(0,1]\to\N$
such that for all $d\in\N$, $\varepsilon\in(0,1]$, $x\in\R^d$ it holds that
\begin{equation}\label{eq:intro:picard-guarantee}
 {\textstyle\sum\nolimits_{n=N(\varepsilon)}^{\infty}
 \bigl(\E\bigl[|U_n^x-u_d(T,x)|^2\bigr]\bigr)^{1/2}\le\varepsilon}
 \qquad\text{and}\qquad
 {\textstyle\sup\nolimits_{\omega\in\Omega}\sum\nolimits_{n=1}^{N(\varepsilon)}\mathcal{W}_n^x(\omega)\le c d^2\varepsilon^{-7}}.
\end{equation}
\end{theorem}
\end{tcolorbox}
\end{samepage}
\begingroup
\makeatletter
\c@footnote=\introNormFootnoteNumber\relax
\let\Hy@footnote@currentHref\introNormFootnoteHref
\makeatother
\footnotetext{Note that for all $n\in\N$,
$v=(v_1,\ldots,v_n)$, $w=(w_1,\ldots,w_n)\in\R^n$ it holds that
$|v|=(|v_1|^2+\ldots+|v_n|^2)^{1/2}$ and
$\langle v,w\rangle=v_1w_1+\ldots+v_nw_n$ (standard norm and scalar product).}
\endgroup
\footnotetext{By a computational operation we mean an arithmetical
operation (an addition, a subtraction, a multiplication, or a division),
a comparison, an evaluation of $F_d$, an evaluation of $u_d(0,\cdot)$,
a scalar standard normal random draw, or a scalar uniform random draw.}

We refer to \cref{thm:intro:explicit} in
\hyperref[sec:intro:long]{Subsection~\ref*{sec:intro:long}} below for an extended
version of \cref{thm:intro:picard}, which also specifies
the employed numerical approximation method in detail. We note that
\cref{eq:intro:picard-guarantee}, in particular, implies that for all
$n\in\N\cap[N(\eps),\infty)$ it holds that
\begin{equation}\label{eq:intro:picard-individual-guarantee}
 \textstyle
 \bigl(\E\bigl[|U_n^x-u_d(T,x)|^2\bigr]\bigr)^{1/2}\le\eps
 \qquad\text{and}\qquad
 \sup_{\omega\in\Omega}\mathcal W_{N(\eps)}^x(\omega)
 \le c d^2\eps^{-7}.
\end{equation}
So, \cref{thm:intro:picard} proves that the \RLP\ method
approximates the solution of the \PDE\ in
\cref{eq:intro:picard-pde} with accuracy $\eps$ with at most
$c d^2\eps^{-7}$ computational operations.
In \cref{eq:intro:picard-data} in \cref{thm:intro:picard}
we assume that the initial value function
$\R^d\ni x\mapsto u_d(0,x)\in\R$ is globally Lipschitz continuous and
that the \PDE\ nonlinearity $F_d$ and its gradient $\nabla F_d$ are
Lipschitz continuous on the ball of radius $2\mathfrak{r}$. We also assume that the
solution function $u_d$ of the \PDE\ in
\cref{eq:intro:picard-pde} is globally bounded.

\subsection{The abstract picture for general RLP approximations}
\label{sec:intro:abstract-picture}

The \RLP\ methods that we propose
can be applied to general classes of \EFPEs\
(cf., \eg, \cite{beckgononjentzen2024,beckjentzenkleinbergkruse2025,hutzenthalerjentzenkrusenguyen2023,meunierreisingerzhang2025,neufeldwu2026}),
much beyond the situation of gradient-dependent semilinear heat \PDEs.
In this subsection we first sketch general \RLP\ methods
in an abstract setting (analogously to \cite[Section~2]{ehjk2017v2} in the case of \MLP\ methods)
and, thereafter, we present
in \cref{thm:intro:explicit} in
\hyperref[sec:intro:long]{Subsection~\ref*{sec:intro:long}} below
an extended version of \cref{thm:intro:picard} above
in the concrete \PDE\ setting.

An important step in this work is to reformulate
and approximate the solution of the considered \PDE\ through
appropriate \EFPEs\ and to approximate the
associated \emph{Picard iterates} of the \EFPEs\ by recursively computable nonlinear \MC\ approximations.
More specifically, let $ (\mathcal V,\hsnorm{\cdot}_{\mathcal V})$ be a real Banach space and
let $\phi\colon\mathcal V\to\mathcal V$ be a contraction. The Banach
fixed-point theorem shows that there exists a unique
$\mathbf u_\infty\in\mathcal V$ which satisfies
\begin{equation}\label{eq:intro:picture:fixed-point}
\mathbf u_\infty=\phi(\mathbf u_\infty).
\end{equation}
Typically, we think of $ \mathcal V $ as a suitable space of functions
and we think of $ \mathbf u_\infty $ as an approximate solution of the problem under consideration
(cf.\ \hyperref[sec:intro:long]{Subsection~\ref*{sec:intro:long}} and
\hyperref[sec:intro:derivation-human]{Subsection~\ref*{sec:intro:derivation-human}} below
for a concrete choice of the function space).
Starting from an arbitrarily chosen $ \mathbf u_0 \in \mathcal V $,
the Picard iterates $ \mathbf u_k \in \mathcal{V} $, $ k \in \N_0 $, satisfy for all $ k \in \N $ that
\begin{equation}
\label{eq:intro:picture:picard}
  \mathbf u_k = \phi( \mathbf u_{k-1} ) .
\end{equation}
Note that
$
  \mathbf u_k
$
converges to
$
  \mathbf u_\infty
$
as $ k $ tends to infinity.
A key ingredient of this work is a suitable \emph{gradient lift identity for
compatible fields} (see \cref{eq:intro:human:compatible-lift-identity} in
\hyperref[sec:intro:derivation-human]{Subsection~\ref*{sec:intro:derivation-human}}
below) which allows us to reformulate and approximate the considered
\PDE\ through the fixed-point equation in \cref{eq:intro:picture:fixed-point}
and, thereby, opens the door to approximate the solution of the \PDE\ by
means of \cref{eq:intro:picture:picard}.

In the next step we intend to replace each update in
\cref{eq:intro:picture:picard} by a computable random approximation.
For this, it is useful to work on a larger measurable space
than $ \mathcal{V} $
which can carry more information than just the elements/functions in $ \mathcal{V} $.
More formally, let $(E,\mathcal E)$ and $(Z,\mathcal Z)$ be measurable spaces, let
$(W,\hsnorm{\cdot}_W)$ be a separable real Banach space,
let $\varphi\colon E\to\mathcal V$ be measurable,
for every $ k, \ell, i, a \in \Z $ let
$\Psi_{k,\ell}^{i,a}\colon Z\times E^{\N}\to W$
be measurable,
for every $k\in\N_0$ let
$\Phi_k\colon Z\times E^{\N}\times W\to E$ be measurable,
let
$ \Theta = \cup_{ r = 1 }^{ \infty }( \N_0 )^r $,
let
$ (\Omega,\mathscr F,\Prob) $ be a probability space,
let $ \ell_0, \ell_1, \ell_2, \ldots \in \N $,
for every $k\in\N_0$, $\theta\in\Theta$ let
$R_k^\theta\colon\Omega\to Z$,
$\mathcal Y_k^\theta\colon\Omega\to E$, and
$\mathcal U_k^\theta\colon\Omega\to\mathcal V$ be \RVs,
and assume for all $k\in\N_0$, $\theta\in\Theta$ that
\begin{equation}\label{eq:intro:picture:mc}
\mathcal Y_{k+1}^\theta
=\Phi_k\biggl(
 R_k^\theta\,,(\mathcal Y_k^{(\theta,i)})_{i\in\N}\,,
 \Psi_{k,\ell_k}^{1,0}\Bigl(
   R_k^\theta\,,(\mathcal Y_k^{(\theta,i)})_{i\in\N}\Bigr)\biggr)
\qquad\text{and}\qquad
\mathcal U_k^\theta=\varphi(\mathcal Y_k^\theta).
\end{equation}
The intended approximation is $\mathcal U_k^\theta\approx\mathbf u_k$.
For every $k\in\N_0$ we have that the $Z$-valued \RVs\
$R_k^\theta\colon\Omega\to Z$, $\theta\in\Theta$, represent the external
randomness that is entered in the $k$-th step and we think of $\ell_k$
as a number related to the number of \MC\ samples used
in the $k$-th step of the approximate Picard iterations in
\cref{eq:intro:picture:mc}. Typically, we have for every
$k\in\N_0$ that $R_k^\theta\colon\Omega\to Z$, $\theta\in\Theta$, are
\iid\ \RVs\ and that $\mathcal Y_k^\theta\colon\Omega\to E$, $\theta\in\Theta$,
are \iid\ \RVs. The function $\varphi$ extracts the state of the approximate
Picard iterates from the larger space $E$. We think of $W$ as the space of
coefficient fields used for the approximate Picard steps.

In the \RLP\ method we do not use \cref{eq:intro:picture:mc} directly but go a step
further and approximate \cref{eq:intro:picture:mc} based on the unbiased
randomization approach for nonlinear functions of expectations in \cite{bg}
(cf.\ also \cite{mcleish2011,rheeglynn2012,rheeglynn2015}).
More formally, for every
$k,\ell\in\N_0$ let $w_{k,\ell}\in\R$,
for every $k,i\in\N_0$ let $L_{k,i}\colon Z\to\N_0$ be measurable,
for every $k\in\N_0$ let
$\mathcal Q_k\colon Z\times E^{\N}\to W$ satisfy for all
$z\in Z$, $\mathbf x\in E^{\N}$ that
\begin{equation}\label{eq:intro:picture:random-level}
\mathcal Q_k(z,\mathbf x)=\frac1{\ell_k}\sum_{i=1}^{\ell_k}
 w_{k,L_{k,i}(z)}\Bigl[\Psi_{k,L_{k,i}(z)}^{i,0}(z,\mathbf x)
                 -\Psi_{k,L_{k,i}(z)-1}^{i,1}(z,\mathbf x)\Bigr],
\end{equation}
for every $k\in\N_0$, $\theta\in\Theta$ let
$\mathbf Y_k^\theta\colon\Omega\to E$ and
$\mathbf U_k^\theta\colon\Omega\to\mathcal V$ be \RVs,
and assume for all $k\in\N_0$, $\theta\in\Theta$ that
\begin{equation}\label{eq:intro:picture:rlp}
\mathbf Y_{k+1}^\theta
=\Phi_k\biggl(
 R_k^\theta\,,(\mathbf Y_k^{(\theta,i)})_{i\in\N}\,,
 \mathcal Q_k\Bigl(
   R_k^\theta\,,(\mathbf Y_k^{(\theta,i)})_{i\in\N}\Bigr)\biggr)
\qquad\text{and}\qquad
\mathbf U_k^\theta=\varphi(\mathbf Y_k^\theta).
\end{equation}
We employ the \RLP\ approximations in
\cref{eq:intro:picture:random-level,eq:intro:picture:rlp} for the approximation
$\mathbf u_\infty\approx\mathbf u_k\approx\mathbf U_k^\theta
=\varphi(\mathbf Y_k^\theta)$.
In \Cref{thm:intro:explicit} (cf.\ \Cref{thm:intro:picard} above) we use concrete
choices for the above spaces and functions to present \RLP\ approximations
for solving gradient-dependent semilinear heat equations without the \COD.

The above outlined \RLP\ approach is strongly inspired by the \MLP\
methodology \cite{ehjk2021,ehjk2019,hjknw2018}.
Also in the \MLP\ method, deterministic Picard iterations approximate a
fixed point and \MC\ samples are used to approximate the fixed point
iteration in a suitable multilevel framework (telescoping sum).
The difference between \MLP\ and \RLP\ comes from the quantity that is
telescoped and the way how randomization enters. In the case of \MLP\ the
levels of the telescoping sum are Picard iterations and in the case of
\RLP\ we telescope over different \MC\ sample sizes to construct
an unbiased estimator for a nonlinear function of an unknown mean. Another significant difference
between concrete \MLP\ and \RLP\ approximations is the way how the fixed point equation is
set up at all (cf.\ \cref{eq:intro:human:regularized-transport-mild} in
\hyperref[sec:intro:human:lifted-equation]{Subsection~\ref*{sec:intro:human:lifted-equation}}
below). Specifically, a key ingredient for the fixed point equations in
this work is the gradient lift identity for compatible fields in
\cref{eq:intro:human:compatible-lift-identity} in
\hyperref[sec:intro:human:compatible-identity]{Subsection~\ref*{sec:intro:human:compatible-identity}}
below.

\begingroup
\setlength{\parindent}{0pt}\setlength{\parskip}{2pt}
\setlength{\jot}{1pt}
\setlength{\abovedisplayskip}{4pt plus 2pt minus 1pt}
\setlength{\belowdisplayskip}{4pt plus 2pt minus 1pt}
\setlength{\abovedisplayshortskip}{4pt plus 2pt minus 1pt}
\setlength{\belowdisplayshortskip}{5pt plus 2pt minus 1pt}
\newpage
\subsection{Computational complexity for RLP approximations (extended version)}\label{sec:intro:long}
We now present an extended version of \cref{thm:intro:picard} which
includes a complete description of the proposed \RLP\ approximations.
We refer to
\hyperref[sec:intro:derivation-human]{Subsection~\ref*{sec:intro:derivation-human}}
below for a rough derivation of the \RLP\ approximations from
\cref{thm:intro:explicit}.

\begin{samepage}
\begin{theorem}\label{thm:intro:explicit}
Let $T,\kappa,L_0,L_1,\mathfrak{r},\mathfrak{R}\in(0,\infty)$ satisfy
$\mathfrak{r}\ge1+e^{L_0T}(T+2)\kappa$ and
$\mathfrak{R}\ge1+2\kappa+(2T+1)(\kappa+2\mathfrak{r}L_0)$,
for every $d\in\N$ let
$u_d\in C^{1,2}([0,T]\times\R^d,\R)$
be bounded, let $F_d\in C^1(\R^{d+1},\R)$,
$\rho_d,f_d\in C(\R^{d+1},\R)$, $\psi_d\in C(\R^{d+1},\R^{d+1})$
satisfy for all $i\in\{0,1\}$, $t\in[0,T]$, $x,y\in\R^d$, $a,v,w\in\R^{d+1}$
with $\max\{\abs v,\abs w\}\le2\mathfrak{r}$ that
\begin{equation}\label{eq:explicit:pde}
 \partial_tu_d(t,x)=\Delta_xu_d(t,x)
 +F_d\bigl(u_d(t,x),\nabla_xu_d(t,x)\bigr),\qquad
 \psi_d(a)=a\min\{1,2(1+\mathfrak{R}^{-2}\abs a^2)^{-1}\},
\end{equation}
\begin{equation}\label{eq:explicit:data}
 |u_d(0,x)-u_d(0,y)|+|\nabla^i F_d(v)-\nabla^i F_d(w)|
 \le \kappa|x-y|+L_i|v-w|,
\end{equation}
\begin{equation}\label{eq:explicit:cutoff}
 |u_d(0,x)|+|F_d(0)|\le \kappa,\qquad
 f_d(a)=\bigl(1-10(\rho_d(a))^3+15(\rho_d(a))^4-6(\rho_d(a))^5\bigr)F_d(a),
\end{equation}
and $\rho_d(a)=\max\bigl\{0,\min\{1,3^{-1}(\mathfrak{r}^{-2}\abs a^2-1)\}\bigr\}$,
let $\nu_d=\max\{j\in\N\colon j!\le d\}$,
let $\chi_d=\lceil(\nu_d)^{5/4}\rceil$,
and let $q_d=\tfrac12-\tfrac1{64\nu_d}$,
let $\Theta=\cup_{k=1}^{\infty}(\N_0)^k$, let
$(\Omega,\mathcal F,\Prob)$ be a probability space,
let $G_d^\theta\colon\Omega\to\R^d\backslash\{0\}$, $(\theta,d)\in\Theta\times\N$,
be independent standard normal \RVs, let $R^\theta\colon\Omega\to(0,1)$,
$\theta\in\Theta$, be \iid\ uniform \RVs,
assume that $(G_d^\theta)_{(\theta,d)\in\Theta\times\N}$ and
$(R^\theta)_{\theta\in\Theta}$ are independent,
for every $d,n,m\in\N$, $\varphi\in C(\R^m,\R)$ let
$\mathcal O_{d,n}^{\varphi}\colon\R^m\times\R^m\to\R^{m+1}$ satisfy
for all $v,w\in\R^m$ that
\begin{equation}\label{eq:explicit:observation}
 \mathcal O_{d,n}^{\varphi}(v,w)=2^{-1}{\textstyle\sum\nolimits_{z\in\{-1,1\}}}
 \varphi\bigl(v+\tfrac{zw}{n(d+1)}\bigr)\bigl(1,zn(d+1)w\bigr),
\end{equation}
for every $d\in\N$, $a\in\N\cap[1,d+1]$,
$v=(v_1,\ldots,v_{d+1})\in\R^{d+1}$ let $\coord{v}{a}=v_a$ and
$\tail{v}=(v_2,v_3,\ldots,v_{d+1})$,
for\footnote{Note that $\N_0=\N\cup\{0\}=\{0,1,2,3,\ldots\}$.}
every $d,n,i\in\N$, $\ell\in\N_0$, $\theta\in\Theta$,
$\tau\in\R$, $x\in\R^d$, $z\in\R^{d+1}$ let
$a_{d,n,i}^{\theta,\ell}(z)\colon\Omega\to\R^{\ell d+1}$,
$\mathcal A_{d,n}^\theta(x)\colon\Omega\to\R^{d+1}$,
$\mathcal H_{d,n}^\theta(z)\colon\Omega\to\R^{2d+1}$,
$L_{n,i}^\theta\colon\Omega\to\mathbb Z$,
$\alpha^\theta,\beta^\theta\colon\Omega\to\R$, and
$X_{\tau,x}^\theta\colon\Omega\to\R^{d+1}$ satisfy
\begin{equation}\label{eq:explicit:observations}
 \mathcal A_{d,n}^\theta(x)=(2d)^{-1}{\textstyle\sum\nolimits_{i=1}^{2d}}\mathcal O_{d,n}^{u_d(0,\,\cdot\,)}(x,G_d^{(2,i,\theta)}),\quad
 (a_{d,n,i}^{\theta,0}(z),a_{d,n,i}^{\theta,1}(z))=\mathcal O_{d,n}^{f_d}(\psi_d(z),G_{d+1}^{(3,i,\theta)}),
\end{equation}
\begin{equation}\label{eq:explicit:coefficient-map}
 \mathcal H_{d,n}^\theta(z)=(2d)^{-1}{\textstyle\sum\nolimits_{i=1}^{2d}}
 \bigl(\tail{a_{d,n,i}^{\theta,1}(z)},
 a_{d,n,i}^{\theta,0}(z)-\langle\tail{\psi_d(z)},\tail{a_{d,n,i}^{\theta,1}(z)}\rangle,
 \tail{\psi_d(z)}\coord{a_{d,n,i}^{\theta,1}(z)}{1}\bigr),
\end{equation}
\begin{equation}\label{eq:explicit:time}
 L_{n,i}^\theta=\min\bigl(\{a\in\N_0\colon R^{(i,a,\theta)}>q_n\}\cup\{\lceil n^{17/5}\rceil+1\}\bigr),
\end{equation}
\begin{equation}\label{eq:explicit:angles}
 (\alpha^\theta,\beta^\theta)=|G_2^{(4,\theta)}|^{-2}
 \bigl(\bigl|(\coord{G_2^{(4,\theta)}}{1})^2
 -(\coord{G_2^{(4,\theta)}}{2})^2\bigr|,
 2\bigl|\coord{G_2^{(4,\theta)}}{1}\coord{G_2^{(4,\theta)}}{2}\bigr|\bigr),
\end{equation}
and $X_{\tau,x}^\theta=\bigl(\tau\alpha^\theta,x+\sqrt2\tau\beta^\theta G_d^{(1,\theta)}\bigr)$,
for every $d\in\N$, $n,j,\ell\in\mathbb Z$, $\theta\in\Theta$ let
$\mathcal B_{d,n,j}^{\theta,\ell}\colon\R^{2d+1}\times\Omega\to\R^{d+\min\{1,|\ell|\}}$
and $P_{d,n,j,\ell}^\theta\colon\R^{d+1}\times\Omega\to\R^{2d+1}$,
assume for all $d,n,j\in\N$, $\ell\in\N_0$, $k\in\{0,1\}$, $\theta\in\Theta$,
$\tau\in\R$, $x,e\in\R^d$ that
$\mathcal B_{d,n,0}^{\theta,1+k}(\tau,x,e)=0$,
$P_{d,n,j,-\ell-1}^\theta(\tau,x)=0$, and
\begin{equation}\label{eq:explicit:empirical-coefficients}
 P_{d,n,j,\ell}^\theta(\tau,x)
  =2^{-\ell}{\textstyle\sum\nolimits_{i=1}^{2^\ell}}\mathcal H_{d,n}^{(\theta,0,i)}\!
                 \bigl(2^{-\ell}{\textstyle\sum\nolimits_{a=1}^{2^\ell}}\mathcal B_{d,n,j-1}^{(\theta,1,a),1}(\tau,x,0)\bigr),
\end{equation}
\begin{equation}\label{eq:explicit:coefficients}
 (\mathcal B_{d,n,j}^{\theta,0}(\tau,x,e),\mathcal B_{d,n,j}^{\theta,-1}(\tau,x,e))
 ={\textstyle\sum\limits_{i=1}^{\chi_n}}{\textstyle\sum\limits_{z=0}^1}
 (-1)^z(q_n)^{-L_{n,i}^{(\theta,1)}}(\chi_n(1-q_n))^{-1}
 P_{d,n,j,L_{n,i}^{(\theta,1)}-z}^{(\theta,1,2+z,i)}
       \bigl(X_{\tau,x}^\theta\bigr),
\end{equation}
\begin{equation}\label{eq:explicit:state-recursion}
\begin{aligned}
 &(\sqrt2)^k \mathcal B_{d,n,j}^{\theta,1+k}(\tau,x,e)
  =\bigl(\langle e,G_d^{(0,\theta)}\rangle\bigr)^k
       \mathcal A_{d,n}^{(\theta,0)}(x+\sqrt2\tau G_d^{(0,\theta)})
       \\&+\pi\tau(\beta^\theta)^{1-k}\bigl(\langle e,G_d^{(1,\theta)}\rangle\bigr)^k
       \Bigl[\tau\alpha^\theta \mathcal B_{d,n,j}^{\theta,-1}(\tau,x,0)
       +\mathcal B_{d,n,j-1}^{(\theta,2),2}
          \bigl(X_{\tau,x}^\theta,\mathcal B_{d,n,j}^{\theta,0}(\tau,x,0)\bigr)\Bigr],
\end{aligned}
\end{equation}

for every $\theta\in\Theta$, $n\in\N$ let
$\mathsf W_{n,j}^\theta\colon\Omega\to\mathbb Z$, $j\in\mathbb Z$,
satisfy for all $j\in\mathbb Z$ that
\begingroup
\thinmuskip=1mu\medmuskip=1mu\thickmuskip=2mu
\begin{equation}\label{eq:explicit:charge-recursion}
 \mathsf W_{n,j}^\theta=
 \Biggl[\min\Biggl\{\lceil n^{17/5}\rceil,
 \mathsf W_{n,j-1}^{(\theta,2)}
 +\!\!{\textstyle\sum\limits_{i=1}^{\chi_n}}\Biggl[
 2^{3+L_{n,i}^{(\theta,1)}}
 +\!\!{\textstyle\sum\limits_{s=2}^3}{\textstyle\sum\limits_{a=1}^{\lfloor2^{L_{n,i}^{(\theta,1)}+2-s}\rfloor}}
 \mathsf W_{n,j-1}^{(\theta,1,s,i,1,a)}\Biggr]\Biggr\}+1\Biggr]
 \mathbf1_{\N}(j),
\end{equation}
\endgroup
for every $d,n\in\N$, $x\in\R^d$ let
$h_n=\min\{a\in\{1,3,5,\ldots\}\colon2^a\ge n^2\}$ and let
$U_n^{\mu,x}\colon\Omega\to\R$, $\mu\in\mathbb Z$,
satisfy for all $\mu\in\N$ that
$U_n^{0,x}=\operatorname{median}\bigl(U_{n!}^{1,x},\ldots,U_{n!}^{h_{n!},x}\bigr)$
and
\begingroup
\renewcommand{\coord}[2]{\bigl[#1\bigr]_{#2}}
\begin{equation}\label{eq:explicit:output}
 U_n^{\mu,x}=
 \Bigl[(\lceil n^{9/8}\rceil)^{-1}
 {\textstyle\sum\nolimits_{i=1}^{\lceil n^{9/8}\rceil}}\coord{\mathcal B_{d,n,\nu_n}^{(\mu,i),1}(\sqrt T,x,0)}{1}\Bigr]
 \mathbf1_{\bigl\{\sum_{i=1}^{\lceil n^{9/8}\rceil}
 \mathsf W_{n,\nu_n}^{(\mu,i)}\le\lceil n^{17/5}\rceil\bigr\}},
\end{equation}
\endgroup
and for every $d,n\in\N$, $x\in\R^d$, $\omega\in\Omega$ let
$\mathcal{W}_n^x(\omega)\in\N$ be the number of computational operations
to compute $U_n^{0,x}(\omega)$ (see \cref{cor:cost:autonomous-explicit.eq:cost:display-split:16,cor:cost:autonomous-explicit.eq:explicit:finite-work} in
\cref{sec:complexity} below for details).
Then there exist $c\in\R$ and a non-increasing $N\colon(0,1]\to\N$
such that for all $d\in\N$, $\varepsilon\in(0,1]$, $x\in\R^d$ it holds that
\begin{equation}\label{eq:explicit:guarantee}
 {\textstyle\sum\nolimits_{n=N(\varepsilon)}^{\infty}
 \bigl(\E\bigl[|U_n^{0,x}-u_d(T,x)|^2\bigr]\bigr)^{1/2}\le\varepsilon}
 \qquad\text{and}\qquad
 {\textstyle\sup\nolimits_{\omega\in\Omega}\sum\nolimits_{n=1}^{N(\varepsilon)}\mathcal{W}_n^x(\omega)\le c d^2\varepsilon^{-7}}.
\end{equation}
\end{theorem}
\end{samepage}
\endgroup
\pagebreak[0]

\begin{figure}[htbp]
\centering
\setlength{\unitlength}{1pt}
\begin{picture}(454,118)
\put(13,0){\begin{picture}(130,118)
 \linethickness{0.35pt}
 \put(0,18){\vector(1,0){126}}\put(0,18){\vector(0,1){72}}
 \multiput(0,18)(40,0){4}{\line(0,-1){3}}
 \put(0,9){\makebox(0,0){$0$}}\put(40,9){\makebox(0,0){$1$}}
 \put(80,9){\makebox(0,0){$2$}}\put(120,9){\makebox(0,0){$3$}}
 \put(0,83){\line(-1,0){3}}\put(-8,83){\makebox(0,0){$1$}}
 \put(60,106){\makebox(0,0){$|\psi_d(v)|/\mathfrak{R}$}}
 \put(60,-1){\makebox(0,0){$|v|/\mathfrak{R}$}}
 \linethickness{0.9pt}
 \qbezier(0,18)(20,50.5)(40,83)
 \qbezier(40,83)(45,82.896)(50,81.415)
 \qbezier(50,81.415)(55,79.968)(60,78)
 \qbezier(60,78)(65,76.052)(70,74)
 \qbezier(70,74)(75,71.958)(80,70)
 \qbezier(80,70)(85,68.046)(90,66.247)
 \qbezier(90,66.247)(95,64.451)(100,62.828)
 \qbezier(100,62.828)(105,61.205)(110,59.752)
 \qbezier(110,59.752)(115,58.299)(120,57)
\end{picture}}
\put(165,0){\begin{picture}(130,118)
 \linethickness{0.35pt}
 \put(0,18){\vector(1,0){126}}\put(0,18){\vector(0,1){72}}
 \multiput(0,18)(40,0){4}{\line(0,-1){3}}
 \put(0,9){\makebox(0,0){$0$}}\put(40,9){\makebox(0,0){$1$}}
 \put(80,9){\makebox(0,0){$2$}}\put(120,9){\makebox(0,0){$3$}}
 \put(0,83){\line(-1,0){3}}\put(-8,83){\makebox(0,0){$1$}}
 \put(60,106){\makebox(0,0){$\rho_d(v)$}}
 \put(60,-1){\makebox(0,0){$|v|/\mathfrak{r}$}}
 \linethickness{0.9pt}
 \put(0,18){\line(1,0){40}}
 \qbezier(40,18)(60,39.667)(80,83)
 \put(80,83){\line(1,0){40}}
\end{picture}}
\put(317,0){\begin{picture}(130,118)
 \linethickness{0.35pt}
 \put(0,18){\vector(1,0){126}}\put(0,18){\vector(0,1){72}}
 \multiput(0,18)(40,0){4}{\line(0,-1){3}}
 \put(0,9){\makebox(0,0){$0$}}\put(40,9){\makebox(0,0){$1$}}
 \put(80,9){\makebox(0,0){$2$}}\put(120,9){\makebox(0,0){$3$}}
 \put(0,83){\line(-1,0){3}}\put(-8,83){\makebox(0,0){$1$}}
 \put(60,106){\makebox(0,0){Multiplier of $F_d$}}
 \put(60,-1){\makebox(0,0){$|v|/\mathfrak{r}$}}
 \linethickness{0.9pt}
 \put(0,83){\line(1,0){40}}
 \qbezier(40,83)(43.333,83)(46.667,82.061)
 \qbezier(46.667,82.061)(50,80.819)(53.333,75.621)
 \qbezier(53.333,75.621)(56.667,70.223)(60,60.47)
 \qbezier(60,60.47)(63.333,50.466)(66.667,39.471)
 \qbezier(66.667,39.471)(70,28.444)(73.333,22.443)
 \qbezier(73.333,22.443)(76.667,18)(80,18)
 \put(80,18){\line(1,0){40}}
\end{picture}}
\end{picture}
\caption{In the left panel we plot $\mathfrak{R}^{-1}|\psi_d(v)|$ (see \cref{eq:explicit:pde})
against $\mathfrak{R}^{-1}|v|\in[0,3]$, in the middle panel we plot $\rho_d(v)$
(see below \cref{eq:explicit:cutoff}) against $\mathfrak{r}^{-1}|v|\in[0,3]$,
and in the right panel we plot the factor in front of $F_d$ in \cref{eq:explicit:cutoff}
against $\mathfrak{r}^{-1}|v|\in[0,3]$.}
\label{fig:intro:localization}
\end{figure}
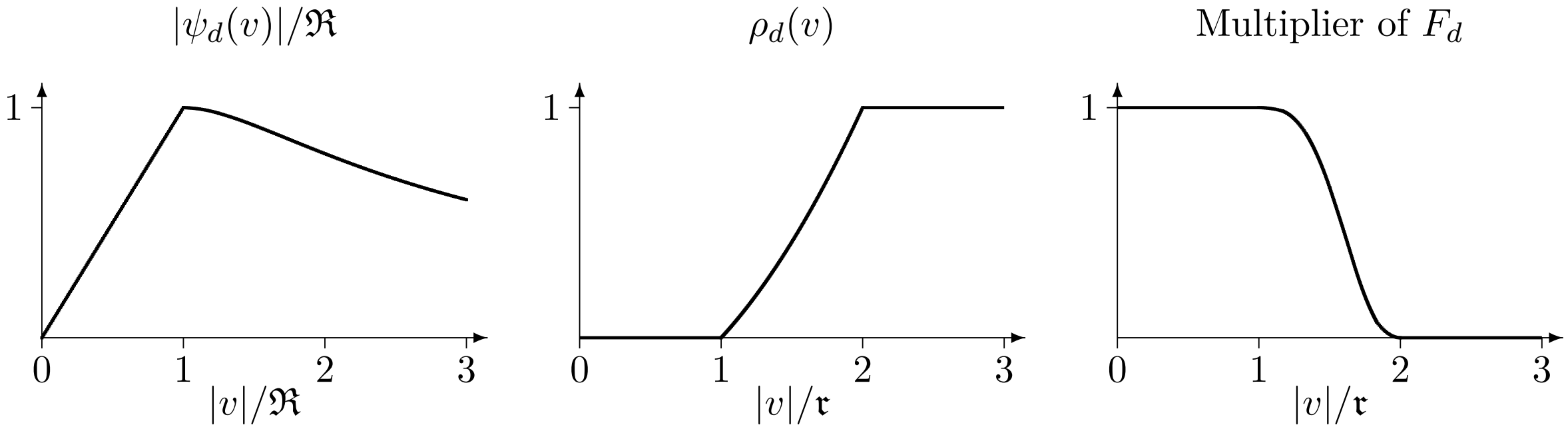

\Cref{thm:intro:explicit} is proved in
\hyperref[sec:spacetime]{Subsection~\ref*{sec:spacetime}}
below. In \cref{eq:explicit:output} in \cref{thm:intro:explicit} the \RLP\ approximations are specified
and in \cref{eq:explicit:guarantee} the $L^2$-distance between the \RLP\ approximations and the exact solution
$u_d\colon[0,T]\times\R^d\to\R$ of the \PDE\ in \cref{eq:explicit:pde} evaluated at the terminal time $t=T$
is bounded from above by an arbitrarily small real number $\varepsilon\in(0,1]$.
To specify the \RLP\ method in \cref{eq:explicit:output} we employ several truncation procedures.
The truncation procedures are formulated through the functions $\psi_d\colon\R^{d+1}\to\R^{d+1}$, $d\in\N$, in
\cref{eq:explicit:pde}, the functions $\rho_d\colon\R^{d+1}\to\R$, $d\in\N$, below
\cref{eq:explicit:cutoff}, and the functions $f_d\colon\R^{d+1}\to\R$, $d\in\N$, in \cref{eq:explicit:cutoff}.
In particular, we employ the truncation functions $\rho_d$, $d\in\N$, to introduce the nonlinearities
$f_d$, $d\in\N$, in \cref{eq:explicit:cutoff}, which are truncated versions of the original \PDE\
nonlinearities $F_d\colon\R^{d+1}\to\R$, $d\in\N$, in \cref{eq:explicit:pde}.
In \cref{fig:intro:localization} we briefly illustrate the effect of the employed truncation procedures graphically.
In the following
\hyperref[sec:intro:derivation-human]{Subsection~\ref*{sec:intro:derivation-human}}
we present a detailed derivation of the numerical method in \cref{thm:intro:explicit}.

\subsection{Derivation of nonlinear RLP approximations}\label{sec:intro:derivation-human}
\begingroup
\renewcommand{\creflastconjunction}{, and~}
\subsubsection{Gradient lift formulation for the regularized partial differential equation (PDE)}\label{sec:intro:human:gradient-lift}
Consider the assumptions of \cref{thm:intro:explicit}, let $d\in\N$,
$g\in C(\R^d,\R)$ satisfy for all $x\in\R^d$ that $g(x)=u_d(0,x)$,
for every $m\in\N$, $w\in C^1(\R^m,\R)$ let
$\glift{w}\in C(\R^m,\R^{m+1})$
satisfy for all $x=(x_1,\ldots,x_m)\in\R^m$ that
\begin{equation}\label{eq:intro:human:gradient-lift}
 \glift{w}(x)=(w(x),(\partial_{x_1}w)(x),\ldots,(\partial_{x_m}w)(x))
 =(w(x),(\nabla w)(x))
\end{equation}
(gradient lift), for every
$n\in\N$, $e\in\R^d$, $w\in C^1(\R^d,\R^n)$ let
$\mathbb{D}_e w\in C(\R^d,\R^n)$ satisfy for all $x\in\R^d$ that
$(\mathbb{D}_e w)(x)=w'(x)e$ (directional derivative), for every
$n\in\N$, $e\in C(\R^d,\R^d)$, $w\in C^1(\R^d,\R^n)$ let
$\mathbb{D}_e w\in C(\R^d,\R^n)$ satisfy for all $x\in\R^d$ that
$(\mathbb{D}_e w)(x)=(\mathbb{D}_{e(x)}w)(x)$ (directional derivative vector field) (cf.\ \cref{def:rec:directional} below),
for every $t\in[0,\infty)$, $m,n\in\N$ and every at most polynomially
growing measurable $w\colon\R^m\to\R^n$ let
$\PP_t w\colon\R^m\to\R^n$ satisfy for all $x\in\R^m$ that
\begin{equation}\label{eq:intro:human:heat}
 (\PP_t w)(x)=\E\bigl[w(x+\sqrt{2t}G_m^{(0)})\bigr]
\end{equation}
(heat \PDE\ evolution), and for every $n,m\in\N$ and every at most
polynomially growing $w\in C(\R^m,\R)$ let
$\Phi_w^n\colon\R^m\to\R$ satisfy
$\Phi_w^n=\PP_{2^{-1}(n(d+1))^{-2}}w$ (regularization).
Note that \cref{eq:explicit:pde} shows for all $t\in[0,T]$ that
\begin{equation}\label{eq:intro:human:mild}
 u_d(t)=\PP_tg+\int_0^t\PP_{t-s}
 \hsparen{F_d\circ\glift{u_d(s)}}\dd s.
\end{equation}
For every $n\in\N$ let
$\mathbf g_n\colon\R^d\to\R$ and
$\mathbf f_n\colon\R^{d+1}\to\R$ satisfy for all $x\in\R^d$,
$z\in\R^{d+1}$ that
\begin{equation}\label{eq:intro:human:regularization}
 \mathbf g_n(x)=\Phi_g^n(x)\qquad\text{and}\qquad
 \mathbf f_n(z)=\Phi_{f_d}^n(z),
\end{equation}
let $\mathbf u_n\in C^{1,2}([0,T]\times\R^d,\R)$ be at most polynomially
growing, and assume for all $t\in[0,T]$, $x\in\R^d$ that
\begin{equation}\label{eq:intro:human:regularized-pde}
 (\partial_t\mathbf u_n)(t,x)=(\Delta_x\mathbf u_n)(t,x)
 +\mathbf f_n\bigl(\mathbf u_n(t,x),(\nabla_x\mathbf u_n)(t,x)\bigr)
 \qquad\text{and}\qquad
 \mathbf u_n(0,x)=\mathbf g_n(x).
\end{equation}
Hence, we obtain for all $n\in\N$, $t\in[0,T]$ that
\begin{equation}\label{eq:intro:human:regularized-mild}
 \mathbf u_n(t)=\PP_t\mathbf g_n+\int_0^t\PP_{t-s}
 \hsparen{\mathbf f_n\circ\glift{\mathbf u_n(s)}}\dd s.
\end{equation}
Combining this with \eqref{eq:intro:human:gradient-lift} and
\eqref{eq:intro:human:heat} shows for all $n\in\N$, $t\in[0,T]$ that
\begin{equation}\label{eq:intro:human:regularized-lifted-mild}
 \glift{\mathbf u_n(t)}=\PP_t\glift{\mathbf g_n}
 +\int_0^t\PP_{t-s}
 \hsparen{\glift{\mathbf f_n\circ\glift{\mathbf u_n(s)}}}\dd s.
\end{equation}
For every $n\in\N$ let $\mathbf U_n\colon[0,T]\times\R^d\to\R^{d+1}$
satisfy for all $t\in[0,T]$, $x\in\R^d$ that
$\mathbf U_n(t,x)=(\glift{\mathbf u_n(t)})(x)$.
Note that \eqref{eq:intro:human:regularized-lifted-mild} shows for all $n\in\N$,
$t\in[0,T]$ that
\begin{equation}\label{eq:intro:human:regularized-vector-mild}
 \mathbf U_n(t)=\PP_t\glift{\mathbf g_n}
 +\int_0^t\PP_{t-s}\hsparen{\glift{\mathbf f_n\circ\mathbf U_n(s)}}\dd s.
\end{equation}
\subsubsection{Gradient lift identity for compatible fields}\label{sec:intro:human:compatible-identity}
For every $n\in\N$ let $b_n\colon\R^{d+1}\to\R^d$ and
$c_n\colon\R^{d+1}\to\R^{d+1}$ satisfy for all
$y\in\R$, $p\in\R^d$ that
\begin{equation}\label{eq:intro:human:coefficients}
 b_n(y,p)=(\nabla_p\mathbf f_n)(y,p)
 \qquad\text{and}\qquad
 c_n(y,p)=\bigl(\mathbf f_n(y,p)-\langle b_n(y,p),p\rangle,
             (\partial_y\mathbf f_n)(y,p)\,p\bigr).
\end{equation}
Note that \cref{eq:intro:human:coefficients} and the chain rule show for all
$n\in\N$, $w\in C^2(\R^d,\R)$, $x\in\R^d$ that
\begin{equation}\label{eq:intro:human:lift}
\begin{split}
 &(\mathbb{D}_{b_n\circ\glift{w}}\glift{w})(x)+c_n(\glift{w}(x))\\
 &=\binom{w'(x)\,b_n(\glift{w}(x))}{(\operatorname{Hess}w)(x)\,b_n(\glift{w}(x))}
 +\binom{(\mathbf f_n\circ\glift{w})(x)-w'(x)\,b_n(\glift{w}(x))}
        {(\partial_y\mathbf f_n)(\glift{w}(x))\,(\nabla w)(x)}
 =\binom{(\mathbf f_n\circ\glift{w})(x)}
        {(\nabla(\mathbf f_n\circ \glift{w}))(x)}.
\end{split}
\end{equation}
Hence, we obtain for all $n\in\N$, $w\in C^2(\R^d,\R)$ that
\begin{equation}\label{eq:intro:human:lift-identity}
 \mathbb{D}_{b_n\circ\glift{w}}\glift{w}+c_n\circ\glift{w}
 =\glift{\mathbf f_n\circ\glift{w}}.
\end{equation}
Therefore, we get for all $n\in\N$,
$W\in\bigl(\cup_{w\in C^2(\R^d,\R)}\{\glift{w}\}\bigr)$ that
\begin{equation}\label{eq:intro:human:compatible-lift-identity}
 \glift{\mathbf f_n\circ W}=\mathbb{D}_{b_n\circ W}W+c_n\circ W.
\end{equation}
\subsubsection{Gradient lift formulation of the PDE using directional derivatives}\label{sec:intro:human:lifted-equation}
Note that \eqref{eq:intro:human:regularized-vector-mild},
\eqref{eq:intro:human:compatible-lift-identity}, and the fact that for all
$n\in\N$, $s\in[0,T]$ it holds that $\mathbf U_n(s)=\glift{\mathbf u_n(s)}$
show that for all $n\in\N$, $t\in[0,T]$ it holds that
\begin{equation}\label{eq:intro:human:regularized-transport-mild}
 \mathbf U_n(t)=\PP_t\glift{\mathbf g_n}
 +\int_0^t\PP_{t-s}
 \hsparen[\big]{\mathbb{D}_{b_n\circ\mathbf U_n(s)}\mathbf U_n(s)
 +c_n\circ\mathbf U_n(s)}\dd s.
\end{equation}
\subsubsection{Monte Carlo representations}\label{sec:intro:human:coefficients}
Observe that the integral transformation theorem and the fact that for all
$m\in\N$, $v=(v_1,\ldots,v_m)\in\R^m$, $i\in\{1,2,\ldots,m\}$ it holds that
$\coord{v}{i}=v_i$ show that for all
$h\in(0,\infty)$, $m\in\N$, $i\in\{1,2,\ldots,m\}$, $x\in\R^m$ and all
at most polynomially growing $\varphi\in C(\R^m,\R)$ it holds that
\begin{equation}\label{eq:intro:human:gaussian-derivative}
\begin{aligned}
 \partial_{x_i}\E\bigl[\varphi(x+hG_m^{(0)})\bigr]
 &=\partial_{x_i}\Bigl[(2\pi)^{-m/2}
 \int_{\R^m}\varphi(x+hy)\exp(-\hsabs{y}^2/2)\dd y\Bigr]\\
 &=\partial_{x_i}\Bigl[(2\pi h^2)^{-m/2}
 \int_{\R^m}\varphi(y)\exp(-\hsabs{y-x}^2/(2h^2))\dd y\Bigr]\\
 &=(2\pi h^2)^{-m/2}h^{-2}
 \int_{\R^m}(y_i-x_i)\varphi(y)\exp(-\hsabs{y-x}^2/(2h^2))\dd y\\
 &=h^{-1}\E\bigl[\coord{G_m^{(0)}}{i}\,
 \varphi(x+hG_m^{(0)})\bigr]\\
 &=(2h)^{-1}\E\bigl[\coord{G_m^{(0)}}{i}\,
 \varphi(x+hG_m^{(0)})\bigr]
 +(2h)^{-1}\E\bigl[\coord{G_m^{(0)}}{i}\,
 \varphi(x+hG_m^{(0)})\bigr]\\
 &=(2h)^{-1}\E\bigl[\coord{G_m^{(0)}}{i}\,
 \varphi(x+hG_m^{(0)})\bigr]
 +(2h)^{-1}\E\bigl[\coord{-G_m^{(0)}}{i}\,
 \varphi(x-hG_m^{(0)})\bigr]\\
 &=(2h)^{-1}\E\bigl[\coord{G_m^{(0)}}{i}
 \bigl(\varphi(x+hG_m^{(0)})
 -\varphi(x-hG_m^{(0)})\bigr)\bigr].
\end{aligned}
\end{equation}
Combining this and \cref{eq:explicit:observation} shows for all
$m,n\in\N$, $v\in\R^m$ and all at most polynomially growing
$\varphi\in C(\R^m,\R)$ that
\begin{equation}\label{eq:intro:human:observation-identity}
 \E[\mathcal O_{d,n}^{\varphi}(v,G_m^{(0)})]
 =\bigl(\Phi_{\varphi}^n(v),\nabla\Phi_{\varphi}^n(v)\bigr)
 =\glift{\Phi_{\varphi}^n}(v).
\end{equation}
Combining this, \cref{eq:explicit:observations}, and
\cref{eq:intro:human:regularization} shows for all $n\in\N$,
$\theta\in\Theta$, $x\in\R^d$ that
\begin{equation}\label{eq:intro:human:observation-means}
 \E[\mathcal A_{d,n}^{\theta}(x)]
 =\bigl(\mathbf g_n(x),(\nabla\mathbf g_n)(x)\bigr)
 =\glift{\mathbf g_n}(x).
\end{equation}
Moreover, note that \cref{eq:explicit:observations,eq:intro:human:regularization,eq:intro:human:observation-identity}
show for all $n\in\N$, $\theta\in\Theta$, $z\in\R^{d+1}$, $i\in\{1,\ldots,2d\}$ that
\begin{equation}\label{eq:intro:human:observation-pair}
 \E\bigl[(a_{d,n,i}^{\theta,0}(z),a_{d,n,i}^{\theta,1}(z))\bigr]
 =\bigl((\mathbf f_n\circ\psi_d)(z),((\nabla\mathbf f_n)\circ\psi_d)(z)\bigr)
 =(\glift{\mathbf f_n}\circ\psi_d)(z).
\end{equation}
For every $n\in\N$ let $H_n=(\mathbb H_n,\mathfrak H_n)\colon\R^{d+1}\to\R^d\times\R^{d+1}$
satisfy for all $z\in\R^{d+1}$ that
$H_n(z)=\bigl(\mathbb H_n(z),\mathfrak H_n(z)\bigr)
=\bigl((b_n\circ\psi_d)(z),(c_n\circ\psi_d)(z)\bigr)$.
Note that \cref{eq:explicit:coefficient-map},
\cref{eq:intro:human:coefficients}, and \cref{eq:intro:human:observation-pair}
show for all $n\in\N$, $\theta\in\Theta$, $z\in\R^{d+1}$ that
\begin{equation}\label{eq:intro:human:coefficient-mean}
 \E[\mathcal H_{d,n}^{\theta}(z)]
 =\bigl((b_n\circ\psi_d)(z),(c_n\circ\psi_d)(z)\bigr)=H_n(z).
\end{equation}
\subsubsection{Picard iteration}\label{sec:intro:human:picard}
For every $n\in\N$ let $\picv{d}{n}{j}\colon[0,\infty)\times\R^d\to\R$,
$j\in\N_0$, satisfy for all $j\in\N$, $t\in[0,\infty)$ that
\begin{equation}\label{eq:intro:human:picard}
 \picv{d}{n}{0}=0\qquad\text{and}\qquad
 \picv{d}{n}{j}(t)=\PP_t\mathbf g_n+\int_0^t\PP_{t-s}
 \hsparen{\mathbf f_n\circ\glift{\picv{d}{n}{j-1}(s)}}\dd s.
\end{equation}
For every $n\in\N$, $j\in\N_0$ let
$\picV{d}{n}{j}\colon[0,\infty)\times\R^d\to\R^{d+1}$ satisfy for all
$t\in[0,\infty)$, $x\in\R^d$ that
$\picV{d}{n}{j}(t,x)=(\glift{\picv{d}{n}{j}(t)})(x)$.
Note that \cref{eq:intro:human:lift-identity} and \cref{eq:intro:human:picard}
show for all $n,j\in\N$, $t\in[0,\infty)$ that
\begin{equation}\label{eq:intro:human:lifted-picard}
 \picV{d}{n}{j}(t)=\PP_t\glift{\mathbf g_n}+\int_0^t\PP_{t-s}
 \hsparen[\big]{\mathbb{D}_{b_n\circ\picV{d}{n}{j-1}(s)}\picV{d}{n}{j-1}(s)
 +c_n\circ\picV{d}{n}{j-1}(s)}\dd s.
\end{equation}
Observe that \cref{eq:explicit:data,eq:explicit:cutoff,eq:intro:human:regularization}
show that for all $n\in\N$, $x\in\R^d$, $z\in\R^{d+1}$ it holds that
$|\mathbf g_n(x)|\le\kappa$, $|(\nabla\mathbf g_n)(x)|\le\kappa$, and
$|\mathbf f_n(z)|\le\kappa+2\mathfrak{r}L_0$.
Combining this, \cref{eq:intro:human:picard}, and a standard a priori estimate
for the gradient of solutions of the heat \PDE\ (see, \eg,
\cref{lem:analytic:heat-h.gradient} in \cref{lem:analytic:heat-h} below)
proves that for all $n\in\N$, $j\in\N_0$, $t\in[0,T]$, $x\in\R^d$ it holds that
\begin{equation}\label{eq:intro:human:picard-bound}
 |\picV{d}{n}{j}(t,x)|\le 2\kappa+(\kappa+2\mathfrak{r}L_0)\bigl(t+2(t/\pi)^{1/2}\bigr)\le \mathfrak{R}-1.
\end{equation}
Note that the function $\psi_d\colon\R^{d+1}\to\R^{d+1}$ in
\cref{thm:intro:explicit} (see \cref{eq:explicit:pde} above) satisfies that
for all $z\in\R^{d+1}$ with $|z|\le \mathfrak{R}$ it holds that $\psi_d(z)=z$.
This and \cref{eq:intro:human:picard-bound} show that for all $n\in\N$,
$j\in\N_0$, $t\in[0,T]$ it holds that
$\psi_d\circ\picV{d}{n}{j}(t)=\picV{d}{n}{j}(t)$.
Combining this, \cref{eq:intro:human:coefficient-mean}, and \cref{eq:intro:human:lifted-picard}
demonstrates for all $n,j\in\N$, $t\in[0,T]$ that
\begin{equation}\label{eq:intro:human:lifted-picard-H}
 \picV{d}{n}{j}(t)=\PP_t\glift{\mathbf g_n}+\int_0^t\PP_{t-s}
 \hsparen[\big]{\mathbb{D}_{\mathbb H_n\circ\picV{d}{n}{j-1}(s)}\picV{d}{n}{j-1}(s)
 +\mathfrak H_n\circ\picV{d}{n}{j-1}(s)}\dd s.
\end{equation}
Moreover, by \cref{lem:analytic:picard-h.factorial} in \cref{lem:analytic:picard-h} below we may choose
constants $c,A\in[1,\infty)$ independently of the dimension such that
for all $n\in\N$, $j\in\N_0$, $t\in[0,T]$, $x\in\R^d$ it holds that
\begin{equation}\label{eq:intro:mc:picard-convergence}
 \bigl|\picV{d}{n}{j}(t,x)-\mathbf U_n(t,x)\bigr|\le\frac{cA^j}{\Gamma(1+j/2)}.
\end{equation}
\subsubsection{Monte Carlo representation of the Picard iterates}\label{sec:intro:human:monte-carlo}
Let $n,j\in\N$, $\theta\in\Theta$, $\tau\in(0,\sqrt T]$, and $x,e\in\R^d$.
To represent $\picV{d}{n}{j}(\tau^2,x)$ and its spatial derivative in the direction $e$
as expectations, we first write \cref{eq:intro:human:lifted-picard-H} in the form
\[
 \picV{d}{n}{j}(\tau^2,x)=(\PP_{\tau^2}\glift{\mathbf g_n})(x)
 +\int_0^{\tau^2}(\PP_{\tau^2-s}\eta_{n,j-1}(s))(x)\dd s,
\]
where for all $s\in[0,T]$ we write
$\eta_{n,j-1}(s)=\mathbb{D}_{\mathbb H_n\circ\picV{d}{n}{j-1}(s)}\picV{d}{n}{j-1}(s)
+\mathfrak H_n\circ\picV{d}{n}{j-1}(s)$.

For the time integral we use the random time $S$ and the random point $Y$ given by
$(\sqrt S,Y)=X_{\tau,x}^\theta$, that is,
$S=(\tau\alpha^\theta)^2$ and $Y=x+\sqrt2\tau\beta^\theta G_d^{(1,\theta)}$.
Note that \cref{eq:explicit:angles} and \cref{lem:oracle:arcsine.law} in
\cref{lem:oracle:arcsine} below show that $\tau\beta^\theta=\sqrt{\tau^2-S}$
and that $S$ has the density $(0,\tau^2)\ni s\mapsto(\pi\sqrt{s(\tau^2-s)})^{-1}\in\R$.
The weight for the time integral is thus the reciprocal of this density at $S$, namely
$\pi\tau\beta^\theta\sqrt S$ almost surely.
By independence of $S$ and $G_d^{(1,\theta)}$, \cref{eq:intro:human:heat} gives
$\E[\eta_{n,j-1}(S,Y)\mid S]=(\PP_{\tau^2-S}\eta_{n,j-1}(S))(x)$ almost surely.

To compute the spatial derivative $\mathbb{D}_e\picV{d}{n}{j}(\tau^2,x)$ we apply
\cref{eq:intro:human:gaussian-derivative} componentwise to the initial term
$(\PP_{\tau^2}\glift{\mathbf g_n})(x)$ with $h=\sqrt2\tau$ and to the integrand
$(\PP_{\tau^2-s}\eta_{n,j-1}(s))(x)$ with $h=\sqrt{2(\tau^2-s)}$ for $s\in(0,\tau^2)$.
Any positive density on the interval $(0,\tau^2)$ with its reciprocal weight gives the
same time integral, and we choose the arcsine density to control the moments in the recursion.
Indeed, at $s=S$ the factor $\sqrt2\tau/h=1/\beta^\theta$ cancels $\beta^\theta$ in
the weight, leaving $\pi\tau\sqrt S$. This and \cref{eq:intro:human:observation-means} give
\begin{equation}\label{eq:intro:mc:representation}
\begin{aligned}
 \picV{d}{n}{j}(\tau^2,x)
 &=\E\Bigl[\mathcal A_{d,n}^{(\theta,0)}(x+\sqrt2\tau G_d^{(0,\theta)})
 +\pi\tau\beta^\theta\sqrt S\,\eta_{n,j-1}(S,Y)\Bigr]\qquad\text{and}\\[3pt]
 \sqrt2\tau\,\mathbb{D}_e\picV{d}{n}{j}(\tau^2,x)
 &=\E\Bigl[\langle e,G_d^{(0,\theta)}\rangle\,
 \mathcal A_{d,n}^{(\theta,0)}(x+\sqrt2\tau G_d^{(0,\theta)})\\
 &\qquad+\pi\tau\langle e,G_d^{(1,\theta)}\rangle\sqrt S\,\eta_{n,j-1}(S,Y)\Bigr].
\end{aligned}
\end{equation}
Both expectations in \cref{eq:intro:mc:representation} involve the preceding Picard iterate
only through $\sqrt S\,\eta_{n,j-1}(S,Y)$. Since $\tau\beta^\theta=\sqrt{\tau^2-S}$ and
$G_d^{(1,\theta)}=(Y-x)/\sqrt{2(\tau^2-S)}$ almost surely, the factors multiplying
this term are functions of $(S,Y)$. By conditioning on $(S,Y)$ we may therefore replace
this term by an estimator with conditional mean $\sqrt S\,\eta_{n,j-1}(S,Y)$,
provided the resulting terms are integrable.

To derive the estimator in \cref{eq:explicit:state-recursion}, set
$z=\picV{d}{n}{j-1}(S,Y)$ and write
\[
 \sqrt S\,\eta_{n,j-1}(S,Y)
 =\sqrt S\,\mathfrak H_n(z)+\sqrt S\,\mathbb{D}_{\mathbb H_n(z)}\picV{d}{n}{j-1}(S,Y).
\]
The two components of $H_n(z)$ give the additive term $\mathfrak H_n(z)$ and the direction
$\mathbb H_n(z)$ in which we differentiate $y\mapsto\picV{d}{n}{j-1}(S,y)$ at $Y$.
If $z$ were known, we could estimate $H_n(z)$ without bias by $\mathcal H_{d,n}^\theta(z)$ from \cref{eq:explicit:coefficient-map}, since by independence and \cref{eq:intro:human:coefficient-mean} its conditional mean given $(S,Y)$ is $H_n(z)$. In \cref{eq:explicit:empirical-coefficients} we approximate
$z$ by the average of $2^\ell$ samples from the preceding Picard step.
Even if this average has conditional mean $z$ given $(S,Y)$, applying $H_n$ to it may
introduce a bias since $H_n$ is in general nonlinear. To remove this bias we use the
randomized telescope of Blanchet and Glynn~\cite{bg} (cf.\ \cref{eq:intro:picture:random-level}).
To obtain the infinite sum in \cref{eq:intro:mc:coefficient-mean}, we omit the cutoff in
\cref{eq:explicit:time} until \hyperref[sec:intro:human:convergence]{Subsection~\ref*{sec:intro:human:convergence}}, and for fixed $n$ the levels $L_{n,i}^{\vartheta}$, $i\in\N$, $\vartheta\in\Theta$, are then \iid\ and independent
of the Gaussian draws, with geometric distribution $\Prob(L_{n,i}^{\vartheta}=\ell)=p_\ell=(1-q_n)q_n^\ell$ for $\ell\in\N_0$.

For every sufficiently large $n\in\N$ we now show by induction on $j\in\{0,\ldots,\nu_n\}$ that for all $\theta\in\Theta$,
$t\in(0,T]$, $x,e\in\R^d$ it holds that
\begin{equation}\label{eq:intro:mc:exact-means}
 \E\bigl[\mathcal B_{d,n,j}^{\theta,1}(\sqrt t,x,0)\bigr]=\picV{d}{n}{j}(t,x)
 \qquad\text{and}\qquad
 \E\bigl[\mathcal B_{d,n,j}^{\theta,2}(\sqrt t,x,e)\bigr]=\sqrt t\,\mathbb{D}_e\picV{d}{n}{j}(t,x)
\end{equation}
(cf.\ \cref{thm:rec:compatibility} below).
The moment bounds in the proof of \cref{cor:cost:autonomous-explicit} below ensure the integrability
used in the induction.

For $j=0$ all terms in \cref{eq:intro:mc:exact-means} vanish.
Let $j\in\{1,\ldots,\nu_n\}$ and assume \cref{eq:intro:mc:exact-means} at $j-1$.
Set $P_{-1}=0$ and for $\ell\in\N_0$ let $P_\ell=P_{d,n,j,\ell}^{\theta}(\sqrt S,Y)$ be the approximation in
\cref{eq:explicit:empirical-coefficients}. Writing $\bar z_\ell$ for the sample mean used to approximate $z$, we have
\[
 \bar z_\ell=2^{-\ell}\sum_{a=1}^{2^\ell}\mathcal B_{d,n,j-1}^{(\theta,1,a),1}(\sqrt S,Y,0)
 \qquad\text{and}\qquad
 P_\ell=2^{-\ell}\sum_{i=1}^{2^\ell}\mathcal H_{d,n}^{(\theta,0,i)}(\bar z_\ell).
\]
Given $(S,Y)$, the $2^\ell$ samples in $\bar z_\ell$ are \iid\ by construction and have mean
$z=\picV{d}{n}{j-1}(S,Y)$ by the first identity in \cref{eq:intro:mc:exact-means} at $j-1$.
Hence $\bar z_\ell$ converges to $z$ almost surely by the strong law of large numbers.
Given $(S,Y,\bar z_\ell)$, the $2^\ell$ observations in $P_\ell$
have mean $H_n(\bar z_\ell)$ by independence and \cref{eq:intro:human:coefficient-mean}.
Since $H_n$ is bounded and continuous, we obtain by bounded convergence that
\[
 \E[P_\ell\mid S,Y]=\E[H_n(\bar z_\ell)\mid S,Y]
 \xrightarrow[\ell\to\infty]{} H_n(z)\quad\text{almost surely}.
\]
To estimate this limit we use the pair
$(b,c)=(\mathcal B_{d,n,j}^{\theta,0}(\tau,x,0),\mathcal B_{d,n,j}^{\theta,-1}(\tau,x,0))$
in \cref{eq:explicit:coefficients}, which is the average of $\chi_n$ weighted differences.
Given $(S,Y)$ and $L_{n,i}^{(\theta,1)}=\ell$, the two approximations in the $i$-th difference in \cref{eq:explicit:coefficients}
have means $\E[P_\ell\mid S,Y]$ and $\E[P_{\ell-1}\mid S,Y]$ by independence.
The weight $1/p_\ell$ cancels the level probability, and hence
\begin{equation}\label{eq:intro:mc:coefficient-mean}
 \E[(b,c)\mid S,Y]
 =\sum_{\ell=0}^{\infty}\E[P_\ell-P_{\ell-1}\mid S,Y]
 =\lim_{\ell\to\infty}\E[P_\ell\mid S,Y]
 =H_n(z).
\end{equation}
In \cref{eq:explicit:state-recursion}, $b$ estimates the direction $\mathbb H_n(z)$ and
$c$ the additive term $\mathfrak H_n(z)$. By construction, the random draws used to evaluate the derivative estimator
$\mathcal B_{d,n,j-1}^{(\theta,2),2}(\sqrt S,Y,b)$ are independent of $(S,Y,b,c)$.
Given $(S,Y,b,c)$, we may therefore treat the point $(S,Y)$ and the direction $b$ as fixed.
Applying the second identity in \cref{eq:intro:mc:exact-means} at $j-1$ to this estimator
with $(t,x,e)=(S,Y,b)$ gives
\[
 \E\bigl[\mathcal B_{d,n,j-1}^{(\theta,2),2}(\sqrt S,Y,b)\mid S,Y,b,c\bigr]
 =\sqrt S\,\mathbb{D}_b\picV{d}{n}{j-1}(S,Y).
\]
We now add $\sqrt S\,c$ and condition on $(S,Y)$. The linearity of
$e\mapsto\mathbb{D}_e\picV{d}{n}{j-1}(S,Y)$ and \cref{eq:intro:mc:coefficient-mean} yield
\begin{equation}\label{eq:intro:mc:bracket-mean}
\begin{aligned}
 \E\Bigl[\sqrt S\,c+\mathcal B_{d,n,j-1}^{(\theta,2),2}(\sqrt S,Y,b)\Bigm|S,Y\Bigr]
 &=\sqrt S\,\E\bigl[c+\mathbb{D}_b\picV{d}{n}{j-1}(S,Y)\mid S,Y\bigr]\\
 &=\sqrt S\,\bigl(\E[c\mid S,Y]+\mathbb{D}_{\E[b\mid S,Y]}\picV{d}{n}{j-1}(S,Y)\bigr)\\
 &=\sqrt S\,\eta_{n,j-1}(S,Y).
\end{aligned}
\end{equation}
When taking expectations in \cref{eq:explicit:state-recursion}, we may replace the expression in square brackets
by its conditional mean $\sqrt S\,\eta_{n,j-1}(S,Y)$ from \cref{eq:intro:mc:bracket-mean},
since its prefactor depends only on $(S,Y)$.
We thus recover the first expectation in \cref{eq:intro:mc:representation} for $k=0$ and the second for $k=1$,
and comparing the left-hand sides gives \cref{eq:intro:mc:exact-means} at $j$ with $t=\tau^2$.
This completes the induction.
\subsubsection{Convergence of RLP approximations}\label{sec:intro:human:convergence}
Here and in \hyperref[sec:intro:human:cost]{Subsection~\ref*{sec:intro:human:cost}} below we write $k$ for the refinement index $n$ in \cref{eq:explicit:output}.
At refinement index $k\in\N$ we take $\nu_k=\max\{j\in\N\colon j!\le k\}$ Picard steps.
For all sufficiently large $k$, \cref{eq:intro:mc:exact-means} with $(n,j,t)=(k,\nu_k,T)$ shows that the first coordinate
of the Monte Carlo estimator has mean $\picv{d}{k}{\nu_k}(T,x)$ for all $x\in\R^d$.
To approximate $u_d(T,x)$ we average $\lceil k^{9/8}\rceil$ independent copies of this coordinate.
For $\mu=1,2,\ldots$ the $\mu$-th average is
\begin{equation}\label{eq:intro:human:ideal-estimator}
 \widehat U_k^{\mu,x}=\lceil k^{9/8}\rceil^{-1}
 {\textstyle\sum\nolimits_{i=1}^{\lceil k^{9/8}\rceil}}
 \coord{\widehat{\mathcal B}_{d,k,\nu_k}^{(\mu,i),1}(\sqrt T,x,0)}{1},
\end{equation}
where $\widehat{\mathcal B}$ is obtained from \cref{eq:explicit:empirical-coefficients,eq:explicit:coefficients,eq:explicit:state-recursion}
using the untruncated levels of \hyperref[sec:intro:human:monte-carlo]{Subsection~\ref*{sec:intro:human:monte-carlo}}.
We now denote these levels by $\widehat L_{k,i}^{\theta}$, so that
$\Prob(\widehat L_{k,i}^{\theta}=\ell)=(1-q_k)q_k^\ell$ for $\ell\in\N_0$.
With $\mathbf u_k$ denoting the solution of \cref{eq:intro:human:regularized-pde},
we bound the error by the sum of the sampling, Picard iteration, and smoothing errors,
\begin{equation}\label{eq:intro:human:ideal-error}
 \E\bigl[|\widehat U_k^{\mu,x}-u_d(T,x)|\bigr]
 \le\E\bigl[|\widehat U_k^{\mu,x}-\picv{d}{k}{\nu_k}(T,x)|\bigr]
 +|\picv{d}{k}{\nu_k}(T,x)-\mathbf u_k(T,x)|
 +|\mathbf u_k(T,x)-u_d(T,x)|.
\end{equation}
Write $L^p=L^p(\Prob;\R)$ for $p\in[1,\infty)$. By \cref{cor:cost:autonomous-explicit.eq:explicit:root-mean}
below the summands in \cref{eq:intro:human:ideal-estimator} are uniformly bounded in $L^{15/8}$
by $\Lambda_{10}$ for large $k$. Hence \cref{lem:sample:mean} below with $p=15/8$ yields
\begin{equation}\label{eq:intro:human:mc-term}
 \E\bigl[|\widehat U_k^{\mu,x}-\picv{d}{k}{\nu_k}(T,x)|\bigr]
 \le\norm{\widehat U_k^{\mu,x}-\picv{d}{k}{\nu_k}(T,x)}_{L^{15/8}}
 \le 2\Lambda_{10}\lceil k^{9/8}\rceil^{-7/15}\le 2\Lambda_{10} k^{-21/40}.
\end{equation}
From \cref{eq:intro:mc:picard-convergence} and the smoothing bound
\cref{cor:cost:autonomous-explicit.eq:explicit:smoothing-error} below we obtain, increasing~$c$~if~necessary,
\begin{align}
 |\picv{d}{k}{\nu_k}(T,x)-\mathbf u_k(T,x)|
 &\le\frac{cA^{\nu_k}}{\Gamma(1+\nu_k/2)},\label{eq:intro:human:picard-term}\\
 |\mathbf u_k(T,x)-u_d(T,x)|&\le ck^{-1}.\label{eq:intro:human:smoothing-term}
\end{align}
In \cref{eq:explicit:charge-recursion,eq:explicit:output} each block $U_k^{\mu,x}$ has a computational budget of $m_k=\lceil k^{17/5}\rceil$.
Using the same draws as in \cref{eq:intro:human:ideal-estimator}, we have
$L_{k,i}^{\theta}=\min\{\widehat L_{k,i}^{\theta},m_k+1\}$ almost surely by \cref{eq:explicit:time}, and reaching the cutoff $m_k+1$ already exceeds the budget (see
\hyperref[sec:intro:human:cost]{Subsection~\ref*{sec:intro:human:cost}} below).
If the budget is exceeded, the block stops and returns zero, and otherwise it agrees almost surely with
$\widehat U_k^{\mu,x}$ (cf.\ \cref{cor:cost:autonomous-explicit.stopped-ideal-output} below).
By \cref{cor:cost:autonomous-explicit.abort-bound,cor:cost:autonomous-explicit.eq:explicit:cap-asymptotic} below the stopping probability tends to zero.

For $a\ge k^{-1/2}$ let $p_k(a)=\Prob(|U_k^{1,x}-\picv{d}{k}{\nu_k}(T,x)|>a)$.
By \cref{eq:intro:human:picard-bound} a stopped block differs from the Picard iterate by at most $\mathfrak R$.
Hence \cref{eq:intro:human:mc-term} and Markov's inequality give, uniformly in $d$ and $x$, for all sufficiently large $k$,
\[
 p_k(a)\le \mathbf1_{\{a\le\mathfrak R\}}\Prob(\text{block $1$ stops})
 +(2\Lambda_{10} k^{-21/40}/a)^{15/8}
 \le \tfrac18\min\{1,(\mathfrak R/a)^{15/8}\}.
\]
Indeed, for $k^{-1/2}\le a\le\mathfrak R$ we have $k^{-21/40}/a\le k^{-1/40}$, and for $a>\mathfrak R$ the stopping term vanishes.

The estimate in \cref{eq:intro:human:mc-term} controls the $L^{15/8}$ norm.
To obtain the $L^2$ error bound in \cref{eq:intro:picard-individual-guarantee}, we take the median of $h_k$ independent blocks,
with $h_k$ the least odd integer such that $2^{h_k}\ge k^2$.
If the median differs from $\picv{d}{k}{\nu_k}(T,x)$ by more than $a$,
at least $r_k=(h_k+1)/2$ blocks must do so.
Independence, a union bound, and $2^{h_k}8^{-r_k}\le k^{-1}$ therefore give for $a\ge k^{-1/2}$
\[
 \Prob\Bigl(\Bigl|\operatorname*{median}_{1\le\mu\le h_k}U_k^{\mu,x}
 -\picv{d}{k}{\nu_k}(T,x)\Bigr|>a\Bigr)
 \le 2^{h_k}p_k(a)^{r_k}\le \frac1k\min\{1,(\mathfrak R/a)^{15r_k/8}\}.
\]
For $k=n!$ we have $\nu_k=n$ and this median is $U_n^{0,x}$ in \cref{thm:intro:explicit}, denoted by $U_n^x$ in \cref{thm:intro:picard}.
Since $15r_k/8>2$ for large $k$, integrating these tail bounds as in
\cref{lem:cost:median-projection} below yields for sufficiently large $n$
(cf.\ \cref{cor:cost:autonomous-explicit.median-sampling-error} below)
\begin{equation}\label{eq:intro:human:median-error}
 \sup_{x\in\R^d}\norm{U_n^{0,x}-\picv{d}{n!}{n}(T,x)}_{L^2}
 \le c(n!)^{-1/2}.
\end{equation}
Using \cref{eq:intro:human:picard-term,eq:intro:human:smoothing-term,eq:intro:human:median-error}, the triangle inequality, and Stirling's formula, we obtain for sufficiently large $n$
\begin{equation}\label{eq:intro:derivation:error}
 \sup_{x\in\R^d}\norm{U_n^{0,x}-u_d(T,x)}_{L^2}
 \le c\biggl((n!)^{-1/2}+\frac{A^n}{\Gamma(1+n/2)}+(n!)^{-1}\biggr)
 \le c(n!)^{-49/100}.
\end{equation}
Choose $c_0>1$ so large that $c\,c_0^{-49/100}\le 1$ and \cref{eq:intro:derivation:error} holds in every dimension for all $n\in\N$ with $n!\ge c_0$.
For $\varepsilon\in(0,1]$ let $N=N(\varepsilon)$ be the least positive integer with
$N!\ge c_0\varepsilon^{-100/49}$.
Then for all $n\ge N$ we have $c(n!)^{-49/100}\le c\,c_0^{-49/100}\varepsilon\le\varepsilon$,
which gives the error bound in \cref{eq:intro:picard-individual-guarantee}.
For the sum of the errors in \cref{eq:explicit:guarantee} see \cref{cor:cost:autonomous-explicit.eq:cost:factorial-error-sum} below.

\subsubsection{Computational cost}\label{sec:intro:human:cost}
To see why the number of recursive calls at fixed $k$ is independent of $d$, let $e_1,\ldots,e_d$ be the standard basis of $\R^d$.
For the direction $b=(b_1,\ldots,b_d)$ in \cref{eq:intro:mc:bracket-mean} we have
\[
 \sqrt S\,\mathbb{D}_b\picV{d}{k}{j-1}(S,Y)
 =\sum_{i=1}^d b_i\sqrt S\,\mathbb{D}_{e_i}\picV{d}{k}{j-1}(S,Y).
\]
Estimating the columns of the spatial Jacobian on the right separately would require $d$ recursive calls.
In \cref{eq:explicit:state-recursion} we estimate the left-hand side with one call in the direction $b$.

The counter $\mathsf W_{k,\nu_k}^{(\mu,i)}$ in \cref{eq:explicit:charge-recursion} adds one per call to \cref{eq:explicit:state-recursion} with $j>0$ and $2^{3+\ell}$ per level-$\ell$ difference in \cref{eq:explicit:coefficients}, up to $m_k+1$.
Again, the block in \cref{eq:explicit:output} stops if the sum over $i$ exceeds $m_k$.

For fixed inputs the averages in \cref{eq:explicit:observations,eq:explicit:coefficient-map} have $2d$ terms of cost $O(d)$ each.
In \cref{eq:explicit:empirical-coefficients} we evaluate $2^\ell$ independent copies of $\mathcal H_{d,k}^\theta$ at one sample mean.
The $2^\ell+\lfloor2^{\ell-1}\rfloor$ evaluations per difference in \cref{eq:explicit:coefficients} cost $O(d^2 2^\ell)$ apart from recursive calls.
This gives $O(d^2)$ operations per unit in \cref{eq:explicit:charge-recursion} and $O(d^2m_k)=O(d^2k^{17/5})$ per block.
Since $h_k=O(1+\ln k)$, we obtain for $k=n!$ (cf.\ \cref{cor:cost:autonomous-explicit.eq:explicit:finite-work} below)
\begin{equation}\label{eq:intro:derivation:work}
 \sup_{x\in\R^d,\,\omega\in\Omega}\mathcal W_n^x(\omega)
 \le c d^2(n!)^{17/5}(1+\ln(n!)).
\end{equation}
Recall that $N=N(\varepsilon)=\min\{j\in\N\colon j!\ge c_0\varepsilon^{-100/49}\}$.
Then $2^{N-2}\le (N-1)!< c_0\varepsilon^{-100/49}$ gives
$N=O(1+|\ln\varepsilon|)$ and $N!<Nc_0\varepsilon^{-100/49}$.
Since $(17/5)(100/49)=340/49<7$, the logarithmic factors in \cref{eq:intro:derivation:work} at $n=N$ are absorbed in $\varepsilon^{-7}$.
This proves the computational cost bound in \cref{eq:intro:picard-individual-guarantee}.
For the sum of the costs in \cref{eq:explicit:guarantee} see
\cref{cor:cost:autonomous-explicit.eq:cost:factorial-work-sum,cor:cost:autonomous-explicit.eq:cost:factorial-work-final} below.
\endgroup

\subsection{Structure of this article}

In \cref{sec:analytic-h} we derive bounds for the two deterministic errors in \cref{eq:intro:human:ideal-error} above.
To estimate the smoothing error, we use \hyperlink{page.\getpagerefnumber{lem:analytic:comparison-h}}{\cref*{lem:analytic:comparison-h}}, which bounds the change in the solution when we perturb the initial value and the nonlinearity.
For the Picard iteration error, \cref{lem:analytic:picard-h} gives a dimension-independent rate of convergence of the Picard iterates and their gradients.

In \cref{sec:sampling} we study the randomized telescope used in \cref{eq:intro:mc:coefficient-mean} above to estimate a nonlinear function of an expectation.
For a bounded Lipschitz continuous function $H$, \cref{lem:sample:exact} bounds the expected number of independent copies of a random vector $X$ needed to estimate $H(\E[X])$ without bias.
In \cref{lem:sample:modulus} we show how to choose the level probabilities so that an $L^r$ bound for $X$, with $1<r\le 2$, yields an $L^p$ bound for the estimator with $p<r$ arbitrarily close to $r$.

In \cref{sec:recursion} we construct two recursive Monte Carlo estimators, one for the gradient lift of a Picard iterate and one for the scaled directional derivative of this lift.
\Cref{prop:rec:moments} bounds their $L^p$ norms, with $p$ decreasing by the same amount at each Picard step.
In \cref{thm:rec:compatibility} we prove that both estimators are unbiased before the stopping rule is applied (cf.\ \cref{eq:intro:mc:exact-means} above).

In \cref{sec:oracles} we give unbiased estimators for the gradient lift of the regularized initial value $\mathbf g_n$ and for the coefficient $H_n(z)$ (cf.\ \cref{eq:intro:human:observation-means,eq:intro:human:coefficient-mean} above).
\Cref{prop:oracle:observations} shows that $O(d)$ evaluations of the initial value $u_d(0,\cdot)$ and of the nonlinearity $F_d$ suffice to obtain estimators whose second moments are bounded independently of $d$.

In \cref{sec:complexity} we study how the cost of the \RLP\ method depends on the dimension $d$ and the prescribed root mean square accuracy $\varepsilon$.
The proof of \hyperref[cor:cost:autonomous-explicit]{Corollary~\ref*{cor:cost:autonomous-explicit}} shows how to keep the final moment exponent for the recursive estimators of \cref{sec:recursion} at $15/8$ regardless of the number of Picard steps.
Using \cref{lem:cost:median-projection}, we derive the $L^2$ error bound for the median in \cref{eq:intro:human:median-error} from the resulting $L^{15/8}$ estimate in \cref{eq:intro:human:mc-term} and a bound on the probability that a block exceeds its budget.
\Cref{thm:cost:modular} shows how to choose the number of Picard steps, the sample sizes, and the budget per block so that the root mean square error is at most $\varepsilon$.
For the method of \cref{thm:intro:explicit} above, we prove in \cref{thm:cost:explicit} that, irrespective of the outcomes of the random draws, computing the first $N(\varepsilon)$ approximations requires at most $cd^2\varepsilon^{-7}$ operations in total.
In \cref{thm:spacetime} we also treat equations in which the nonlinearity $F_d$ depends explicitly on time and space.
In \hyperref[sec:implementation]{Subsection~\ref*{sec:implementation}} we analyze a variant of the \RLP\ method for selected \PDEs.
Here we assume that we can also evaluate the first derivatives of the initial value and the nonlinearity, which allows us to omit the averages over $2d$ observations in \cref{eq:explicit:observations,eq:explicit:coefficient-map} above (see \cref{prop:oracle:derivative-modules}).
For eight families of \PDEs, \hyperref[cor:implementation:budget-clock]{Corollary~\ref*{cor:implementation:budget-clock}} shows that $c(d+1)\varepsilon^{-9}$ operations in exact arithmetic suffice to approximate $u_d(1,x)$ with root mean square error at most $\varepsilon$.

\section{Scalar heat equations and dimension-independent estimates}
\label{sec:analytic-h}

In this section we derive bounds for the smoothing error and the Picard iteration error in the \RLP\ approximation of solutions of semilinear heat \PDEs.
To estimate the smoothing error, we use \cref{lem:analytic:comparison-h} below, which bounds the change in the solution when we perturb the initial value and the nonlinearity.
For smooth data we prove in \cref{lem:analytic:picard-h} below that the Picard iterates and their gradients converge at a rate independent of the dimension.

\newcommand{\spacetimeextension}[1]{\cfadd{def:analytic:autonomous-extension}\widehat{#1}}
\begingroup
\csname @cref@compressfalse\endcsname
\renewcommand{\creflastconjunction}{, and~}

\subsection{Heat evolution and convolution estimates}
\label{sec:analytic:heat}

\begin{athm}{definition}{def:analytic:norms}
Let $\hsparen{W,\hsnorm{\cdot}_W}$ be a normed vector space.
Then
\begin{enumerate}[label=(\roman*)]
\item\llabel{supremum} for every nonempty $V$ and every
$f\colon V\to W$ we denote by $\hsnorm{f}_\infty\in\hsbrackets{0,\infty}$ the extended real number
given by $\hsnorm{f}_\infty=\sup_{x\in V}\hsnorm{f\hsparen{x}}_W$,
\item\llabel{lipschitz} for every normed vector space $\hsparen{V,\hsnorm{\cdot}_V}$ and every $f\colon V\to W$ we denote by
$\Lip\hsparen{f}\in\hsbrackets{0,\infty}$ the extended real number given by
\begin{equation}\llabel{lipschitz-formula}
 \Lip\hsparen{f}=\inf\hsparen[\big]{\hsset{L\in\hsclosedopen{0,\infty}\colon
 \forall\,x,y\in V\colon\hsparen{\hsnorm{f\hsparen{x}-f\hsparen{y}}_W\le L\hsnorm{x-y}_V}}\cup\hsset{\infty}},
\end{equation}
\item\llabel{operator} for every normed vector space $\hsparen{V,\hsnorm{\cdot}_V}$ and every linear $A\colon V\to W$ we denote by
$\hsnorm{A}_{\op}\in\hsbrackets{0,\infty}$ the extended real number given by
$\hsnorm{A}_{\op}=\sup_{x\in V,\,\hsnorm{x}_V\le1}\hsnorm{A\hsparen{x}}_W$,
\item\llabel{lp-norm} for every $p\in\hsclosedopen{1,\infty}$, every measure space
$\hsparen{\Omega,\mathcal A,\mu}$, and every measurable $X\colon\Omega\to W$
we denote by $\lpnorm{X}_{L^p\hsparen{\mu;W}}\in\hsbrackets{0,\infty}$ the extended real number given by
\begin{equation}\llabel{lp-formula}
 \lpnorm{X}_{L^p\hsparen{\mu;W}}
 =\hsparen[\big]{\textstyle\int_\Omega\hsnorm{X\hsparen{\omega}}_W^p\,\mu\hsparen{\dd\omega}}^{1/p},
\end{equation}
and
\item\llabel{lp-space} for every $p\in\hsclosedopen{1,\infty}$ and every measure space
$\hsparen{\Omega,\mathcal A,\mu}$ with the property that $W$ is separable we denote by
$\hsparen{\mathcal L^p\hsparen{\mu;W},L^p\hsparen{\mu;W}}$ the pair given by
\begin{equation}\llabel{lp-functions}
 \mathcal L^p\hsparen{\mu;W}
 =\hsset[\big]{X\in\hsset{Y\in W^\Omega\colon Y\text{ is measurable}}\colon
 \lpnorm{X}_{L^p\hsparen{\mu;W}}<\infty}
\end{equation}
and
\begin{equation}\llabel{lp-quotient}
 L^p\hsparen{\mu;W}
 =\mathcal L^p\hsparen{\mu;W}\big/\hsset[\big]{X\in\mathcal L^p\hsparen{\mu;W}\colon
 \lpnorm{X}_{L^p\hsparen{\mu;W}}=0}.
\end{equation}
\end{enumerate}
\cfout
\end{athm}

\begin{athm}{definition}{def:analytic:heat-h}
Let $d,m\in\N$, $t\in\hsclosedopen{0,\infty}$ and let $h\colon\R^d\to\R^m$ be bounded and
measurable.
Then we denote by $\PP_t h\colon\R^d\to\R^m$ the function which satisfies for
all $x\in\R^d$ that
\begin{equation}\llabel{kernel}
 \hsparen{\PP_t h}\hsparen{x}=
 \begin{cases}
  h\hsparen{x}&\colon t=0\\
  \displaystyle\int_{\R^d}
  \hsparen{4\pi t}^{-d/2}h\hsparen{y}\exp\hsparen{-\hsabs{y-x}^2/\hsparen{4t}}\dd y
  &\colon t>0\ifnocf.
 \end{cases}
\end{equation}
\cfout[.]
\end{athm}

\begin{athm}{lemma}{lem:analytic:potential-measurable-h}
Let $d\in\N$, $T\in\hsparen{0,\infty}$ and let
$k\colon\hsopenclosed{0,T}\times\R^d\to\R$ be bounded and measurable \cfload.
Then it holds for all $t\in\hsopenclosed{0,T}$, $x\in\R^d$ that
\begin{equation}\llabel{integrand}
 \hsparen{0,t}\ni s\mapsto\hsparen[\big]{\heatP_{t-s} k\hsparen{s,\cdot}}\hsparen{x}\in\R
\end{equation}
is bounded and measurable \cfout.
\end{athm}
\begin{aproof}
Throughout this proof let $p\colon\hsparen{0,\infty}\times\R^d\to\hsparen{0,\infty}$ satisfy for all $r\in\hsparen{0,\infty}$, $z\in\R^d$ that
$p\hsparen{r,z}=\hsparen{4\pi r}^{-d/2}\exp\hsparen{-\hsabs{z}^2/\hsparen{4r}}$ \cfload.
\argument{the fact that for all $r\in\hsparen{0,\infty}$ it holds that
 \begin{equation}\llabel{gaussian-integral}
  \int_{\R^d}\exp\hsparen{-\hsabs{z}^2/\hsparen{4r}}\dd z=\hsparen{4\pi r}^{d/2}
 \end{equation};
}{that $p$ is continuous and that for all $r\in\hsparen{0,\infty}$ it holds that
\begin{equation}\llabel{kernel-mass}
 \int_{\R^d}p\hsparen{r,z}\dd z=1\dott
\end{equation}}
\argument{\lref{kernel-mass}; the assumption that $k$ is bounded and measurable;
 Tonelli's theorem;
}{that for all $t\in\hsopenclosed{0,T}$, $x\in\R^d$, $s\in\hsparen{0,t}$ it holds that
$\hsparen{0,t}\ni r\mapsto\hsparen{\heatP_{t-r} k\hsparen{r,\cdot}}\hsparen{x}\in\R$ is measurable and that
\begin{equation}\llabel{bound}
 \hsabs{\hsparen{\heatP_{t-s} k\hsparen{s,\cdot}}\hsparen{x}}
 \le\sup_{\hsparen{r,y}\in\hsopenclosed{0,T}\times\R^d}\hsabs{k\hsparen{r,y}}<\infty\dott
\end{equation}}
\argument{\lref{bound};}{\lref{integrand}\dott}
\end{aproof}

\begin{athm}{definition}{def:analytic:potential-h}
Let $d\in\N$, $T\in\hsparen{0,\infty}$ and let
$k\colon\hsopenclosed{0,T}\times\R^d\to\R$ be bounded and measurable \cfload.
Then we denote by $\JJ_k=\hsparen{\JJ_k\hsparen{t,x}}_{\hsparen{t,x}\in\hsbrackets{0,T}\times\R^d}
\colon\hsbrackets{0,T}\times\R^d\to\R$ the function which
satisfies for all $t\in\hsbrackets{0,T}$, $x\in\R^d$ that
\cfadd{lem:analytic:potential-measurable-h}
\begin{equation}\llabel{potential}
 \JJ_k\hsparen{t,x}=\int_0^t\hsparen[\big]{\heatP_{t-s} k\hsparen{s,\cdot}}\hsparen{x}\dd s\ifnocf.
\end{equation}
\cfout[.]
\end{athm}

\begin{athm}{lemma}{lem:analytic:heat-h}
Let $d\in\N$, $T\in\hsparen{0,\infty}$, let
$\hsparen{\Omega,\mathcal F,\Prob}$ be a probability space,
let $G\colon\Omega\to\R^d$ be a standard normal \RV,
let $h\colon\R^d\to\R$ and $k\colon\hsopenclosed{0,T}\times\R^d\to\R$ be bounded and
measurable,
let $m\colon\hsopenclosed{0,T}\to\R$ be measurable, and assume for all
$s\in\hsopenclosed{0,T}$, $y\in\R^d$ that $\hsabs{k\hsparen{s,y}}\le m\hsparen{s}$ \cfload.
Then
\begin{enumerate}[label=(\roman*)]
\item\llabel{smoothness} it holds for all $t\in\hsparen{0,\infty}$ that
$\heatP_t h\in C^1\hsparen{\R^d,\R}$,
\item\llabel{gaussian} it holds for all $t\in\hsparen{0,\infty}$, $x\in\R^d$ that
$\hsparen{\heatP_t h}\hsparen{x}=\E\hsbrackets{h\hsparen{x+\sqrt{2t}\,G}}$,
\item\llabel{score} it holds for all $t\in\hsparen{0,\infty}$, $x,y\in\R^d$ that
${\hsinner{y,\hsparen{\grad{\heatP_t h}}\hsparen{x}} =\hsparen{2t}^{-1/2}\E\hsbrackets{\hsinner{y,G}h\hsparen{x+\sqrt{2t}\,G}}}$,
\item\llabel{gradient} it holds for all $t\in\hsparen{0,\infty}$, $x\in\R^d$ that
${\hsabs{\hsparen{\grad{\heatP_t h}}\hsparen{x}} \le\hsparen{\pi t}^{-1/2} \hsparen{{\textstyle\sup_{y\in\R^d}\hsabs{h\hsparen{y}}}}}$,
\item\llabel{lipschitz} it holds for all $\lambda,t\in\hsclosedopen{0,\infty}$,
$x,y\in\R^d$ with $\forall\,v,w\in\R^d\colon
\hsabs{h\hsparen{v}-h\hsparen{w}}\le\lambda\hsabs{v-w}$ that
${\hsabs{\hsparen{\heatP_t h}\hsparen{x}-\hsparen{\heatP_t h}\hsparen{y}}\le\lambda\hsabs{x-y}}$,
\item\llabel{potential-smoothness} it holds for all $t\in\hsopenclosed{0,T}$ that
$\heatJ_k\hsparen{t,\cdot}\in C^1\hsparen{\R^d,\R}$,
\item\llabel{value} it holds for all $t\in\hsopenclosed{0,T}$, $x\in\R^d$ that
${\hsabs{\heatJ_k\hsparen{t,x}}\le{\textstyle\int_0^t m\hsparen{s}\dd s}}$,
\item\llabel{spatial-gradient} it holds for all $t\in\hsopenclosed{0,T}$, $x\in\R^d$ that
${\hsabs{\hsparen{\grad[x]{\heatJ_k}}\hsparen{t,x}} \le{\textstyle\int_0^t\hsparen{\pi\hsparen{t-s}}^{-1/2}m\hsparen{s}\dd s}}$,
\item\llabel{pair} it holds for all $t\in\hsopenclosed{0,T}$, $x\in\R^d$ that
\begin{equation}\llabel{pair-formula}
 \hsabs{\hsparen[\big]{\heatJ_k\hsparen{t,x},\hsparen{\grad[x]{\heatJ_k}}\hsparen{t,x}}}
 \le{\textstyle\int_0^t\hsparen[\big]{1+\hsparen{\pi\hsparen{t-s}}^{-1/2}}m\hsparen{s}\dd s},
\end{equation}
\item\llabel{radius} it holds for all $t\in\hsopenclosed{0,T}$, $x\in\R^d$ that
\begin{equation}\llabel{radius-formula}
 \hsabs{\hsparen[\big]{\heatJ_k\hsparen{t,x},\hsparen{\grad[x]{\heatJ_k}}\hsparen{t,x}}}
 \le\hsparen[\big]{{\textstyle\sup_{s\in\hsopenclosed{0,T}}m\hsparen{s}}}\hsparen{t^2+\pi^{-1}4t}^{1/2},
\end{equation}
and
\item\llabel{continuous} it holds that
$\heatJ_k\in C\hsparen{\hsbrackets{0,T}\times\R^d,\R}$\ifnocf.
\end{enumerate}
\cfout[.]
\end{athm}
\begin{aproof}
Throughout this proof let $B=\sup_{s\in\hsopenclosed{0,T},\,y\in\R^d}\hsabs{k\hsparen{s,y}}$,
and for every $t\in\hsparen{0,\infty}$ let $p_t\colon\R^d\to\hsparen{0,\infty}$ satisfy for all $z\in\R^d$ that
\begin{equation}\llabel{kernel}
 p_t\hsparen{z}=\hsparen{4\pi t}^{-d/2}\exp\hsparen{-\hsabs{z}^2/\hsparen{4t}}\ifnocf.
\end{equation}
\cfload[.]
\argument{the assumption that $G$ is a standard normal \RV\unskip ;
 the change-of-variables formula for Lebesgue integrals;
}{that for all $t\in\hsparen{0,\infty}$, $x\in\R^d$ it holds that
\begin{equation}\llabel{representation}
 \hsparen{\heatP_t h}\hsparen{x}=\int_{\R^d}h\hsparen{y}p_t\hsparen{y-x}\dd y
 =\E\hsbrackets{h\hsparen{x+\sqrt{2t}\,G}}\dott
\end{equation}}
\argument{the fact that for all $y\in\R^d$ it holds that $\E\hsbrackets{\hsabs{\hsinner{y,G}}}=\hsparen{2/\pi}^{1/2}\hsabs{y}$;
 the fact that for all $t\in\hsparen{0,\infty}$ it holds that
 \begin{equation}\llabel{gaussian-integral}
  \int_{\R^d}\exp\hsparen{-\hsabs{z}^2/\hsparen{4t}}\dd z=\hsparen{4\pi t}^{d/2}
 \end{equation};
}{that for all $t\in\hsparen{0,\infty}$, $y\in\R^d$ it holds that
\begin{equation}\llabel{kernel-moment}
 \int_{\R^d}p_t\hsparen{z}\dd z=1
 \qquad\text{and}\qquad
 \int_{\R^d}\hsabs{\hsinner{y,z}}p_t\hsparen{z}\dd z=2\hsparen{t/\pi}^{1/2}\,\hsabs{y}\dott
\end{equation}}
\argument{\lref{representation}; \lref{kernel-moment};
 the assumption that $h$ is bounded;
 the fact that for all $t\in\hsparen{0,\infty}$, $x,y\in\R^d$ it holds that $\hsparen{\grad{\hsparen{p_t\hsparen{y-\cdot}}}}\hsparen{x}=\hsparen{y-x}p_t\hsparen{y-x}/\hsparen{2t}$;
 the dominated convergence theorem;
}{\lref{smoothness,gaussian,score}\dott}
\startnewargseq
\argument{\lref{score}; \lref{kernel-moment};
 the fact that for all $z\in\R^d$ it holds that $\hsabs{z}=\sup_{y\in\R^d,\,\hsabs{y}\le1}\hsabs{\hsinner{y,z}}$;
}{\lref{gradient}\dott}
\startnewargseq
\argument{\lref{representation}; the triangle inequality for Lebesgue integrals;
}{\lref{lipschitz}\dott}
\startnewargseq
\argument{\lref{kernel-moment};
 the fact that for all $s\in\hsopenclosed{0,T}$, $y\in\R^d$ it holds that $\hsabs{k\hsparen{s,y}}\le\min\hsset{B,m\hsparen{s}}$;
 the dominated convergence theorem;
}{that for all $s\in\hsopenclosed{0,T}$, $r\in\hsparen{0,\infty}$, $x,y\in\R^d$ it holds that $\heatP_r k\hsparen{s,\cdot}\in C^1\hsparen{\R^d,\R}$ and
\begin{equation}\llabel{source-score}
 \hsinner{y,\hsparen{\grad{\heatP_r k\hsparen{s,\cdot}}}\hsparen{x}}
 =\hsparen{2r}^{-1}\int_{\R^d}\hsinner{y,z-x} p_r\hsparen{z-x}k\hsparen{s,z}\dd z\dott
\end{equation}}
\argument{\lref{kernel-moment}; \lref{source-score};
 the fact that for all $s\in\hsopenclosed{0,T}$, $y\in\R^d$ it holds that $\hsabs{k\hsparen{s,y}}\le\min\hsset{B,m\hsparen{s}}$;
}{that for all $s\in\hsopenclosed{0,T}$, $r\in\hsparen{0,\infty}$, $x\in\R^d$ it holds that
\begin{equation}\llabel{source-gradient}
 \hsabs{\hsparen{\heatP_r k\hsparen{s,\cdot}}\hsparen{x}}\le\min\hsset{B,m\hsparen{s}}
 \qquad\text{and}\qquad
 \hsabs{\hsparen{\grad{\heatP_r k\hsparen{s,\cdot}}}\hsparen{x}}\le\hsparen{\pi r}^{-1/2}\min\hsset{B,m\hsparen{s}}\dott
\end{equation}}
\argument{\lref{source-score}; Tonelli's theorem;
}{that for all $t\in\hsopenclosed{0,T}$, $x\in\R^d$ it holds that
\begin{equation}\llabel{time-measurable}
 \hsparen{0,t}\ni s\mapsto\hsparen{\hsparen{\heatP_{t-s} k\hsparen{s,\cdot}}\hsparen{x},\hsparen{\grad{\heatP_{t-s} k\hsparen{s,\cdot}}}\hsparen{x}}\in\R^{d+1}
\end{equation}
is measurable\dott}
\argument{\lref{source-gradient}; \lref{time-measurable};
 the fact that for all $t\in\hsopenclosed{0,T}$ it holds that $\int_0^t\hsparen{t-s}^{-1/2}\dd s=2\sqrt t$;
 the mean value theorem; the dominated convergence theorem;
}{that for all $t\in\hsopenclosed{0,T}$ it holds that
$\heatJ_k\hsparen{t,\cdot}\in C^1\hsparen{\R^d,\R}$
and that for all $x=\hsparen{x_1,\ldots,x_d}\in\R^d$ it holds that
\begin{equation}\llabel{potential-gradient-representation}
 \begin{aligned}
 \hsparen{\grad[x]{\heatJ_k}}\hsparen{t,x}
 =\hsparen{\hsparen{\partial_{x_1}\heatJ_k}\hsparen{t,x},\ldots,\hsparen{\partial_{x_d}\heatJ_k}\hsparen{t,x}}
 =\int_0^t\hsparen{\grad{\heatP_{t-s} k\hsparen{s,\cdot}}}\hsparen{x}\dd s\dott
 \end{aligned}
\end{equation}}
\argument{\lref{source-gradient}; \lref{potential-gradient-representation};
 the triangle inequality for Lebesgue integrals;
 the fact that for all $a\in\R$, $b\in\R^d$ it holds that $\hsabs{\hsparen{a,b}}\le\hsabs{a}+\hsabs{b}$;
}{\lref{potential-smoothness,value,spatial-gradient,pair}\dott}
\startnewargseq
\argument{\lref{value,spatial-gradient};
 the fact that for all $a\in\R$, $b\in\R^d$ it holds that $\hsabs{\hsparen{a,b}}^2=\hsabs{a}^2+\hsabs{b}^2$;
 the fact that for all $t\in\hsopenclosed{0,T}$ it holds that $\int_0^t\hsparen{\pi\hsparen{t-s}}^{-1/2}\dd s=2\hsparen{t/\pi}^{1/2}$;
}{\lref{radius}\dott}
\startnewargseq
\argument{\lref{kernel}; \lref{source-gradient}; the dominated convergence theorem;
}{that for all $t\in\hsbrackets{0,T}$, $x\in\R^d$ it holds that
\begin{equation}\llabel{potential-continuity}
 \limsup_{\hsparen{s,y}\to\hsparen{t,x},\,\hsparen{s,y}\in\hsbrackets{0,T}\times\R^d}
 \hsabs[\big]{\heatJ_k\hsparen{s,y}-\heatJ_k\hsparen{t,x}}=0\dott
\end{equation}}
\argument{\lref{potential-continuity};}{\lref{continuous}\dott}
\end{aproof}

\begin{athm}{lemma}{lem:analytic:heat-contraction}
Let $d,m\in\N$ and let $h\colon\R^d\to\R^m$ be bounded and measurable \cfload.
Then it holds for all $t\in\hsclosedopen{0,\infty}$ that
$\supnorm{\heatP_t h}_\infty\le\supnorm{h}_\infty$ \cfout.
\end{athm}
\begin{aproof}
\argument{
 the assumption that $h$ is bounded and measurable;
 the fact that for all $r\in\hsparen{0,\infty}$ it holds that
 $\int_{\R^d}\hsparen{4\pi r}^{-d/2}\exp\hsparen{-\hsabs{y}^2/\hsparen{4r}}\dd y=1$;
 the triangle inequality;
}{that for all $t\in\hsclosedopen{0,\infty}$ it holds that
 $\supnorm{\heatP_t h}_\infty\le\supnorm{h}_\infty$\dott}
\end{aproof}

\begin{athm}{lemma}{lem:analytic:heat-differentiation}
\setlength{\emergencystretch}{6em}
Let $d\in\N$, $T\in\hsparen{0,\infty}$,
$h=\hsparen{h\hsparen{x}}_{x\in\R^d}\in C^\infty\hsparen{\R^d,\R}$,
let $k=\hsparen{k\hsparen{s,x}}_{\hsparen{s,x}\in\hsopenclosed{0,T}\times\R^d}
\colon\hsopenclosed{0,T}\times\R^d\to\R$ be measurable,
assume for all $s\in\hsopenclosed{0,T}$ that $k\hsparen{s,\cdot}\in C^\infty\hsparen{\R^d,\R}$,
assume for\footnote{Note that for all $m\in\N$, all open $U\subseteq\R^m$,
and all $f=\hsparen{f\hsparen{y_1,\dots,y_m}}_{\hsparen{y_1,\dots,y_m}\in U}\in C^\infty\hsparen{U,\R}$,
$\gamma=\hsparen{\gamma_1,\dots,\gamma_m}\in\hsparen{\N_0}^m$ it holds that
$\partial^\gamma f=\partial_{y_1}^{\gamma_1}\cdots\partial_{y_m}^{\gamma_m}f$.} all $\alpha\in\hsparen{\N_0}^d$ that
$\supnorm{\partial^\alpha h}_\infty+
\sup_{s\in\hsopenclosed{0,T},\,x\in\R^d}\hsabs{\hsparen{\partial^\alpha\hsbrackets{k\hsparen{s,\cdot}}}\hsparen{x}}<\infty$,
and let $u=\hsparen{u\hsparen{t,x}}_{\hsparen{t,x}\in\hsbrackets{0,T}\times\R^d}
\colon\hsbrackets{0,T}\times\R^d\to\R$ satisfy for all $t\in\hsbrackets{0,T}$, $x\in\R^d$ that
\begin{equation}\llabel{evolution}
 u\hsparen{t,x}=\hsparen{\heatP_t h}\hsparen{x}+\heatJ_k\hsparen{t,x}\ifnocf.
\end{equation}
\cfload[.]
Then
\begin{enumerate}[label=(\roman*)]
\item\llabel{regularity} it holds for all $\alpha\in\hsparen{\N_0}^d$ that
$\hsparen{\hsbrackets{0,T}\times\R^d\ni\hsparen{t,x}\mapsto
\hsparen{\partial^\alpha\hsbrackets{u\hsparen{t,\cdot}}}\hsparen{x}\in\R}
\in C\hsparen{\hsbrackets{0,T}\times\R^d,\R}$,
\item\llabel{derivative} it holds for all $t\in\hsbrackets{0,T}$, $\alpha\in\hsparen{\N_0}^d$ that
\begin{equation}\llabel{eq:derivative}
 \begin{aligned}
 \partial^\alpha\hsbrackets{u\hsparen{t,\cdot}}
 =\heatP_t\hsparen{\partial^\alpha h}
   +\int_0^t\partial^\alpha\hsbrackets{\heatP_{t-s}k\hsparen{s,\cdot}}\dd s=\heatP_t\hsparen{\partial^\alpha h}
   +\int_0^t\heatP_{t-s}\hsparen{\partial^\alpha\hsbrackets{k\hsparen{s,\cdot}}}\dd s,
 \end{aligned}
\end{equation}
and
\item\llabel{bound} it holds for all $t\in\hsbrackets{0,T}$, $\alpha\in\hsparen{\N_0}^d$ that
\begin{equation}\llabel{eq:bound}
 \supnorm{\partial^\alpha\hsbrackets{u\hsparen{t,\cdot}}}_\infty
 \le\supnorm{\partial^\alpha h}_\infty
 +t\sup_{s\in\hsopenclosed{0,T},\,x\in\R^d}\hsabs{\hsparen{\partial^\alpha\hsbrackets{k\hsparen{s,\cdot}}}\hsparen{x}}.
\end{equation}
\end{enumerate}
\cfout
\end{athm}
\begin{aproof}
\argument{
 \lref{evolution};
 the assumption that $h\in C^\infty\hsparen{\R^d,\R}$;
 the assumption that $k$ is measurable;
 the assumption that for all $s\in\hsopenclosed{0,T}$ it holds that
 $k\hsparen{s,\cdot}\in C^\infty\hsparen{\R^d,\R}$;
 the assumption that for all $\alpha\in\hsparen{\N_0}^d$ it holds that
 $\supnorm{\partial^\alpha h}_\infty+
 \sup_{s\in\hsopenclosed{0,T},\,x\in\R^d}\hsabs{\hsparen{\partial^\alpha\hsbrackets{k\hsparen{s,\cdot}}}\hsparen{x}}<\infty$;
 the change-of-variables formula;
 the dominated convergence theorem;
}{\lref{regularity,derivative}\dott}
\startnewargseq
\argument{
 \lref{eq:derivative};
 \cref{lem:analytic:heat-contraction};
 the triangle inequality for Lebesgue integrals;
}{\lref{bound}\dott}
\end{aproof}

\subsection{Mild solutions and comparison}
\label{sec:analytic:mild}

\begin{athm}{definition}{def:analytic:autonomous-extension}
Let $T\in\hsparen{0,\infty}$, $d\in\N$ \cfload.
\cfconsiderloaded{def:analytic:autonomous-extension}%
Then
\begin{enumerate}[label=(\roman*)]
\item\llabel{extension} for every $F\in C\hsparen{\R^{d+1},\R}$ we denote by
$\spacetimeextension{F}\in C\hsparen{\hsbrackets{0,T}\times\R^d\times\R^{d+1},\R}$
the function which satisfies for all $t\in\hsbrackets{0,T}$, $x\in\R^d$, $z\in\R^{d+1}$
that $\spacetimeextension{F}\hsparen{t,x,z}=F\hsparen{z}$ and
\item\llabel{notation} for every $F\in C\hsparen{\hsbrackets{0,T}\times\R^d\times\R^{d+1},\R}$
we denote by $\spacetimeextension{F}\in C\hsparen{\hsbrackets{0,T}\times\R^d\times\R^{d+1},\R}$
the function which satisfies for all $t\in\hsbrackets{0,T}$, $x\in\R^d$, $z\in\R^{d+1}$
that $\spacetimeextension{F}\hsparen{t,x,z}=F\hsparen{t,x,z}$\ifnocf.
\end{enumerate}
\cfout[.]
\end{athm}

\begin{athm}{definition}{def:analytic:mild-h}
Let $d\in\N$, $T\in\hsparen{0,\infty}$,
$F\in C\hsparen{\R^{d+1},\R}\cup C\hsparen{\hsbrackets{0,T}\times\R^d\times\R^{d+1},\R}$,
let $g\colon\R^d\to\R$ be bounded and Lipschitz continuous,
and let $u=\hsparen{u\hsparen{t,x}}_{\hsparen{t,x}\in\hsbrackets{0,T}\times\R^d}
\colon\hsbrackets{0,T}\times\R^d\to\R$ be a function \cfload.
Then we say that $u$ is a mild solution of $\hsparen{F,g}$ if and only if
\begin{enumerate}[label=(\roman*)]
\item\llabel{continuous} it holds that $u\in C\hsparen{\hsbrackets{0,T}\times\R^d,\R}$,
\item\llabel{bounded} it holds that $u$ is bounded,
\item\llabel{differentiable} it holds for all $t\in\hsopenclosed{0,T}$ that
$\hsparen{\R^d\ni x\mapsto u\hsparen{t,x}\in\R}\in C^1\hsparen{\R^d,\R}$,
\item\llabel{gradient} it holds that $\hsopenclosed{0,T}\times\R^d\ni\hsparen{t,x}\mapsto\hsparen{\grad[x]{u}}\hsparen{t,x}\in\R^d$ is bounded and measurable, and
\item\llabel{integral} it holds that
$\hsopenclosed{0,T}\times\R^d\ni\hsparen{s,y}\mapsto
\spacetimeextension{F}\hsparen[\big]{s,y,\hsparen{u\hsparen{s,y},\hsparen{\grad[x]{u}}\hsparen{s,y}}}\in\R$
is bounded and measurable and it holds for all $t\in\hsbrackets{0,T}$, $x\in\R^d$ that
\begin{equation}\llabel{identity}
 u\hsparen{t,x}=\hsparen{\heatP_tg}\hsparen{x}+\int_0^t
 \hsparen[\big]{\heatP_{t-s} \spacetimeextension{F}\hsparen{s,\cdot,\hsparen{u\hsparen{s,\cdot},\hsparen{\grad[x]{u}}\hsparen{s,\cdot}}}}\hsparen{x}\dd s\ifnocf.
\end{equation}
\end{enumerate}
\cfout[.]
\end{athm}

\begin{athm}{lemma}{lem:analytic:comparison-h}
Let $d\in\N$, $T\in\hsparen{0,\infty}$, $L_1,L_2,L_3,L_4,L_5\in\R$,
$F_1,F_2\in C\hsparen{\R^{d+1},\R}\cup C\hsparen{\hsbrackets{0,T}\times\R^d\times\R^{d+1},\R}$,
$g_1,g_2\in C\hsparen{\R^d,\R}$ satisfy
$\supnorm{g_1-g_2}_\infty\le L_4$ and
$\supnorm{\spacetimeextension{F}_1-\spacetimeextension{F}_2}_\infty\le L_5$,
assume for all $i\in\hsset{1,2}$, $t\in\hsbrackets{0,T}$, $x,y\in\R^d$, $v,w\in\R^{d+1}$ that
$\supnorm{\spacetimeextension{F}_i\hsparen{\cdot,\cdot,0}}_\infty<\infty$,
$\max\hsset{\supnorm{g_i}_\infty,\lipconstant\hsparen{g_i}}\le L_3$, and
\begin{equation}\llabel{nonlinearity}
 \hsabs{\spacetimeextension{F}_i\hsparen{t,x,v}-\spacetimeextension{F}_i\hsparen{t,y,w}}
 \le L_1\hsabs{v-w}+L_2\hsabs{x-y},
\end{equation}
and for every $i\in\hsset{1,2}$ let $u_i=\hsparen{u_i\hsparen{t,x}}_{\hsparen{t,x}\in\hsbrackets{0,T}\times\R^d}
\colon\hsbrackets{0,T}\times\R^d\to\R$
be a \mildsolution\ solution of $\hsparen{F_i,g_i}$ \cfload.
Then it holds for all $t\in\hsbrackets{0,T}$, $x\in\R^d$ that
\begin{equation}\llabel{bound}
 \hsabs{u_1\hsparen{t,x}-u_2\hsparen{t,x}}\le e^{L_1t}\hsparen{L_4+tL_5}\ifnocf.
\end{equation}
\cfout[.]
\end{athm}
\begin{aproof}
Throughout this proof let $\lambda=2d+2L_1+1$, let $p\colon\hsparen{0,\infty}\times\R^d\to\hsparen{0,\infty}$ satisfy for all $r\in\hsparen{0,\infty}$, $z\in\R^d$ that
$p\hsparen{r,z}=\hsparen{4\pi r}^{-d/2}\exp\hsparen{-\hsabs{z}^2/\hsparen{4r}}$,
and for every $i\in\hsset{1,2}$ let $k_i\colon\hsopenclosed{0,T}\times\R^d\to\R$
satisfy for all $t\in\hsopenclosed{0,T}$, $x\in\R^d$ that
\begin{equation}\llabel{source}
 k_i\hsparen{t,x}=\spacetimeextension{F}_i\hsparen[\big]{t,x,\hsparen{u_i\hsparen{t,x},\hsparen{\grad[x]{u_i}}\hsparen{t,x}}}\ifnocf.
\end{equation}
\cfload[.]
\argument{\lref{nonlinearity}; \lref{source};
 the assumption that for all $i\in\hsset{1,2}$ it holds that
 $\supnorm{\spacetimeextension{F}_i\hsparen{\cdot,\cdot,0}}_\infty<\infty$ and that
 $u_i$ is a \mildsolution\ solution of $\hsparen{F_i,g_i}$;
}{that \llabel{bounded-measurable}$k_1$ and $k_2$ are bounded and measurable\dott}
\argument{the assumption that for all $i\in\hsset{1,2}$ it holds that $u_i$ is a \mildsolution\ solution of $\hsparen{F_i,g_i}$;
 \lref{source}; \lref{bounded-measurable};
 Fubini's theorem;
 the fact that for all $h,r\in\hsparen{0,\infty}$, $x,z\in\R^d$ it holds that
 \begin{equation}\llabel{kernel-convolution}
  \int_{\R^d}p\hsparen{h,x-y}p\hsparen{r,y-z}\dd y=p\hsparen{h+r,x-z}
 \end{equation};
}{that for all $i\in\hsset{1,2}$, $t\in\hsopenclosed{0,T}$, $h\in\hsparen{0,t}$, $x\in\R^d$ it holds that
\begin{equation}\llabel{restart}
 \begin{aligned}
 &u_i\hsparen{t,x}
 =\hsparen{\heatP_t g_i}\hsparen{x}
   +\int_0^{t-h}\hsparen{\heatP_{t-r}k_i\hsparen{r,\cdot}}\hsparen{x}\dd r
   +\int_{t-h}^t\hsparen{\heatP_{t-r}k_i\hsparen{r,\cdot}}\hsparen{x}\dd r\\
 &=\int_{\R^d}\int_{\R^d}p\hsparen{h,x-y}p\hsparen{t-h,y-z}g_i\hsparen{z}\dd z\dd y\\
 &+\int_0^{t-h}\int_{\R^d}\int_{\R^d}
   p\hsparen{h,x-y}p\hsparen{t-h-r,y-z}k_i\hsparen{r,z}\dd z\dd y\dd r
   +\int_{t-h}^t\hsparen{\heatP_{t-r}k_i\hsparen{r,\cdot}}\hsparen{x}\dd r\\
 &=\int_{\R^d}p\hsparen{h,x-y}\hsbrackets[\Big]{\hsparen{\heatP_{t-h}g_i}\hsparen{y}
   +\int_0^{t-h}\hsparen{\heatP_{t-h-r}k_i\hsparen{r,\cdot}}\hsparen{y}\dd r}\dd y+\int_{t-h}^t\hsparen{\heatP_{t-r}k_i\hsparen{r,\cdot}}\hsparen{x}\dd r\\
 &=\hsparen[\Big]{\heatP_h\hsparen[\Big]{\heatP_{t-h}g_i
   +\int_0^{t-h}\heatP_{t-h-r}k_i\hsparen{r,\cdot}\dd r}}\hsparen{x}
   +\int_{t-h}^t\hsparen{\heatP_{t-r}k_i\hsparen{r,\cdot}}\hsparen{x}\dd r\\
 &=\hsparen{\heatP_h u_i\hsparen{t-h,\cdot}}\hsparen{x}
   +\int_{t-h}^t\hsparen{\heatP_{t-r}k_i\hsparen{r,\cdot}}\hsparen{x}\dd r\dott
 \end{aligned}
\end{equation}}
\argument{\lref{restart}; the fact that $k_1$ and $k_2$ are bounded and measurable;
 \cref{lem:analytic:heat-h.spatial-gradient} in \cref{lem:analytic:heat-h};
}{that for all $i\in\hsset{1,2}$, $t\in\hsopenclosed{0,T}$, $h\in\hsparen{0,t}$, $x\in\R^d$ it holds that
\begin{equation}\llabel{gradient-approximation}
 \hsabs{\hsparen{\grad[x]{u_i}}\hsparen{t,x}-\hsparen{\grad{\heatP_h u_i\hsparen{t-h,\cdot}}}\hsparen{x}}
 \le 2\hsparen{h/\pi}^{1/2}\supnorm{k_i}_\infty\dott
\end{equation}}
\argument{\cref{lem:analytic:heat-h.score} in \cref{lem:analytic:heat-h};
 the fact that $u_1$ and $u_2$ are bounded and continuous; the dominated convergence theorem;
}{that for all $i\in\hsset{1,2}$, $h\in\hsparen{0,T}$ it holds that
\begin{equation}\llabel{smoothed-gradient}
 \hsopenclosed{h,T}\times\R^d\ni\hsparen{t,x}\mapsto
 \hsparen{\grad{\heatP_h u_i\hsparen{t-h,\cdot}}}\hsparen{x}\in\R^d
\end{equation}
is continuous\dott}
\argument{\lref{gradient-approximation}; \lref{smoothed-gradient};
 the fact that $k_1$ and $k_2$ are bounded;
}{that for all $i\in\hsset{1,2}$, $a\in\hsparen{0,T}$ it holds that
\begin{equation}\llabel{gradient-continuity}
 \hsparen{\grad[x]{u_i}}\vert_{\hsbrackets{a,T}\times\R^d}\in C\hsparen{\hsbrackets{a,T}\times\R^d,\R^d}\dott
\end{equation}}
\argument{\lref{source}; \lref{gradient-continuity};
 the fact that $u_1$ and $u_2$ are continuous;
 the fact that $\spacetimeextension{F}_1$ and $\spacetimeextension{F}_2$ are continuous;
}{that $k_1,k_2\in C\hsparen{\hsopenclosed{0,T}\times\R^d,\R}$\dott}

In the following for every $\varepsilon\in\hsset{-1,1}$
let $w_\varepsilon=\hsparen{w_\varepsilon\hsparen{t,x}}_{\hsparen{t,x}\in\hsbrackets{0,T}\times\R^d}
\colon\hsbrackets{0,T}\times\R^d\to\R$ satisfy $w_\varepsilon=\varepsilon\hsparen{u_1-u_2}$,
let $q_\varepsilon\colon\hsbrackets{0,T}\times\R^d\to\R$
satisfy for all $t\in\hsbrackets{0,T}$, $x\in\R^d$ that
\begin{equation}\llabel{quotient}
 q_\varepsilon\hsparen{t,x}=\frac{e^{-\lambda t}\hsparen[\big]{w_\varepsilon\hsparen{t,x}-e^{L_1t}\hsparen{L_4+tL_5}}}{1+\hsabs{x}^2},
\end{equation}
let $M_\varepsilon=\sup_{t\in\hsbrackets{0,T},\,x\in\R^d}q_\varepsilon\hsparen{t,x}$,
and let $\phi_\varepsilon=\hsparen{\phi_\varepsilon\hsparen{t,x}}_{\hsparen{t,x}\in\hsbrackets{0,T}\times\R^d}
\colon\hsbrackets{0,T}\times\R^d\to\R$ satisfy for all $t\in\hsbrackets{0,T}$, $x\in\R^d$ that
\begin{equation}\llabel{barrier}
 \phi_\varepsilon\hsparen{t,x}=e^{L_1t}\hsparen{L_4+tL_5}+M_\varepsilon e^{\lambda t}\hsparen{1+\hsabs{x}^2}\ifnocf.
\end{equation}
\cfload[.]
\startnewargseq
\argument{\lref{nonlinearity}; the assumption that $\supnorm{g_1-g_2}_\infty\le L_4$;
 the assumption that $\supnorm{\spacetimeextension{F}_1-\spacetimeextension{F}_2}_\infty\le L_5$;
}{that
\begin{equation}\llabel{signs}
 \min\hsset{L_1,L_4,L_5}\ge0\dott
\end{equation}}
\argument{\lref{quotient}; \lref{barrier};
 the fact that for all $\varepsilon\in\hsset{-1,1}$, $t\in\hsbrackets{0,T}$, $x\in\R^d$ it holds that $q_\varepsilon\hsparen{t,x}\le M_\varepsilon$;
}{that for all $\varepsilon\in\hsset{-1,1}$, $t\in\hsbrackets{0,T}$, $x\in\R^d$ it holds that
\begin{equation}\llabel{global-bound}
 w_\varepsilon\hsparen{t,x}\le\phi_\varepsilon\hsparen{t,x}\dott
\end{equation}}
\argument{\lref{quotient}; \lref{signs}; the fact that for all $\varepsilon\in\hsset{-1,1}$ it holds that $w_\varepsilon$ is bounded and continuous;
 the fact that for all $\varepsilon\in\hsset{-1,1}$, $x\in\R^d$ it holds that $w_\varepsilon\hsparen{0,x}=\varepsilon\hsparen{g_1\hsparen{x}-g_2\hsparen{x}}$;
 the assumption that $\supnorm{g_1-g_2}_\infty\le L_4$;
}{that for all $\varepsilon\in\hsset{-1,1}$, $t\in\hsbrackets{0,T}$, $x\in\R^d$ it holds that
$q_\varepsilon$ is continuous, that $q_\varepsilon\hsparen{0,x}\le0$, and that
\begin{equation}\llabel{decay}
 \hsabs{q_\varepsilon\hsparen{t,x}}\le\hsparen{1+\hsabs{x}^2}^{-1}\hsparen[\big]{\supnorm{w_\varepsilon}_\infty+e^{L_1T}\hsparen{L_4+TL_5}}\dott
\end{equation}}
\argument{\lref{quotient}; \lref{barrier}; \lref{decay}; the extreme value theorem;
}{that for all $\varepsilon\in\hsset{-1,1}$ with $M_\varepsilon>0$
there exist $s\in\hsopenclosed{0,T}$, $y\in\R^d$ such that
\begin{equation}\llabel{contact}
 w_\varepsilon\hsparen{s,y}=\phi_\varepsilon\hsparen{s,y}\dott
\end{equation}}
\argument{\lref{nonlinearity}; \lref{source}; \lref{barrier}; \lref{signs}; \lref{global-bound};
 the assumption that $\supnorm{\spacetimeextension{F}_1-\spacetimeextension{F}_2}_\infty\le L_5$;
}{that for all $\varepsilon\in\hsset{-1,1}$, $s\in\hsopenclosed{0,T}$, $y\in\R^d$ with $M_\varepsilon>0$ and $w_\varepsilon\hsparen{s,y}=\phi_\varepsilon\hsparen{s,y}$ it holds that
$\hsparen{\grad[x]{w_\varepsilon}}\hsparen{s,y}=\hsparen{\grad[x]{\phi_\varepsilon}}\hsparen{s,y}$ and
\begin{equation}\llabel{source-at-contact}
 \varepsilon\hsparen{k_1\hsparen{s,y}-k_2\hsparen{s,y}}
 \le L_1\hsparen{\phi_\varepsilon\hsparen{s,y}+\hsabs{\hsparen{\grad[x]{\phi_\varepsilon}}\hsparen{s,y}}}+L_5\dott
\end{equation}}
\argument{\lref{restart}; \lref{barrier}; \lref{global-bound};
 the fact that for all $h\in\hsparen{0,\infty}$, $y\in\R^d$ it holds that
 \begin{equation}\llabel{kernel-second-moment}
  \int_{\R^d}p\hsparen{h,y-z}\dd z=1
  \qquad\text{and}\qquad
  \int_{\R^d}p\hsparen{h,y-z}\hsabs{z}^2\dd z=\hsabs{y}^2+2dh
 \end{equation};
}{that for all $\varepsilon\in\hsset{-1,1}$, $s\in\hsopenclosed{0,T}$, $h\in\hsparen{0,s}$, $y\in\R^d$ with $w_\varepsilon\hsparen{s,y}=\phi_\varepsilon\hsparen{s,y}$ it holds that
\begin{equation}\llabel{contact-increment}
 \phi_\varepsilon\hsparen{s,y}-\phi_\varepsilon\hsparen{s-h,y}
 \le 2dhM_\varepsilon e^{\lambda\hsparen{s-h}}
 +\varepsilon\int_{s-h}^s\hsparen[\big]{\heatP_{s-r}\hsparen{k_1\hsparen{r,\cdot}-k_2\hsparen{r,\cdot}}}\hsparen{y}\dd r\dott
\end{equation}}
\argument{\lref{contact-increment}; the fact that $k_1$ and $k_2$ are bounded and continuous;
 \cref{lem:analytic:heat-h.gaussian} in \cref{lem:analytic:heat-h}; the dominated convergence theorem;
}{that for all $\varepsilon\in\hsset{-1,1}$, $s\in\hsopenclosed{0,T}$, $y\in\R^d$ with $w_\varepsilon\hsparen{s,y}=\phi_\varepsilon\hsparen{s,y}$ it holds that
\begin{equation}\llabel{contact-derivative}
 \hsparen{\partial_t\phi_\varepsilon}\hsparen{s,y}-2dM_\varepsilon e^{\lambda s}
 \le\varepsilon\hsparen{k_1\hsparen{s,y}-k_2\hsparen{s,y}}\dott
\end{equation}}
\argument{\lref{barrier}; \lref{signs};
 the fact that for all $s\in\hsopenclosed{0,T}$ it holds that
 $\frac{\dd}{\dd s}\hsbrackets{e^{L_1s}\hsparen{L_4+sL_5}}=e^{L_1s}\hsparen{L_1\hsparen{L_4+sL_5}+L_5}$;
 the fact that for all $y\in\R^d$ it holds that $2\hsabs{y}\le 1+\hsabs{y}^2$;
}{that for all $\varepsilon\in\hsset{-1,1}$, $s\in\hsopenclosed{0,T}$, $y\in\R^d$ with $M_\varepsilon>0$ it holds that
\begin{equation}\llabel{strict}
 \hsparen{\partial_t\phi_\varepsilon}\hsparen{s,y}-2dM_\varepsilon e^{\lambda s}
 >L_1\hsparen{\phi_\varepsilon\hsparen{s,y}+\hsabs{\hsparen{\grad[x]{\phi_\varepsilon}}\hsparen{s,y}}}+L_5\dott
\end{equation}}
\argument{\lref{contact}; \lref{source-at-contact}; \lref{contact-derivative}; \lref{strict};
}{that \llabel{nonpositive-supremum}for all $\varepsilon\in\hsset{-1,1}$ it holds that $M_\varepsilon\le0$\dott}
\argument{\lref{nonpositive-supremum}; \lref{barrier}; \lref{global-bound};
}{that for all $\varepsilon\in\hsset{-1,1}$, $t\in\hsbrackets{0,T}$, $x\in\R^d$ it holds that
\begin{equation}\llabel{signed-bound}
 \varepsilon\hsparen{u_1\hsparen{t,x}-u_2\hsparen{t,x}}\le e^{L_1t}\hsparen{L_4+tL_5}\dott
\end{equation}}
\argument{\lref{signed-bound};
}{\lref{bound}\dott}
\end{aproof}

\subsection{Existence, uniqueness, and regularity}
\label{sec:analytic:existence}

\begin{athm}{proposition}{prop:analytic:solution-h}
Let $d\in\N$, $T\in\hsparen{0,\infty}$, $L_1,L_2,L_3,L_4,L_5\in\R$,
$F\in C\hsparen{\R^{d+1},\R}\cup C\hsparen{\hsbrackets{0,T}\times\R^d\times\R^{d+1},\R}$,
$g\in C\hsparen{\R^d,\R}$ satisfy for all $t\in\hsbrackets{0,T}$, $x\in\R^d$, $v\in\R^{d+1}$ that
\begin{equation}\llabel{data}
 \hsabs{\spacetimeextension{F}\hsparen{t,x,0}}\le L_1,\qquad
 \lipconstant\hsparen{\spacetimeextension{F}\hsparen{t,x,\cdot}}\le L_2,
\end{equation}
\begin{equation}\llabel{spatial-data}
 \lipconstant\hsparen{\spacetimeextension{F}\hsparen{t,\cdot,v}}\le L_3,
 \qquad \supnorm{g}_\infty\le L_4,
 \qquad\text{and}\qquad \lipconstant\hsparen{g}\le L_5\ifnocf.
\end{equation}
\cfload[.]
Then there exists $u=\hsparen{u\hsparen{t,x}}_{\hsparen{t,x}\in\hsbrackets{0,T}\times\R^d}
\in C\hsparen{\hsbrackets{0,T}\times\R^d,\R}$ such that
\begin{enumerate}[label=(\roman*)]
\item\llabel{solution} it holds that $u$ is a \mildsolution\ solution of
$\hsparen{F,g}$,
\item\llabel{uniqueness} it holds that for all $v\in C\hsparen{\hsbrackets{0,T}\times\R^d,\R}$
with the property that $v$ is a \mildsolution\ solution of $\hsparen{F,g}$ we have that $u=v$,
\item\llabel{regularity} it holds\footnote{Note that for all $d\in\N$,
intervals $I\subseteq\R$ with nonempty interior,
$f=\hsparen{f\hsparen{t,x_1,\dots,x_d}}_{\hsparen{t,x_1,\dots,x_d}\in I\times\R^d}\in C\hsparen{I\times\R^d,\R}$
it holds that $f\in C^{1,2}\hsparen{I\times\R^d,\R}$ if and only if for all
$i,j\in\hsset{1,2,\dots,d}$ it holds that
$\partial_{x_i}f,\partial_{x_i}\partial_{x_j}f\in C\hsparen{I\times\R^d,\R}$
and $\hsparen[\big]{I\times\R^d\ni\hsparen{t,x_1,\dots,x_d}\mapsto
\lim_{s\to t,\,s\in I\setminus\hsset{t}}
\frac{f\hsparen{s,x_1,\dots,x_d}-f\hsparen{t,x_1,\dots,x_d}}{s-t}\in\R}
\in C\hsparen{I\times\R^d,\R}$.} that
$u\vert_{\hsopenclosed{0,T}\times\R^d}\in C^{1,2}\hsparen{\hsopenclosed{0,T}\times\R^d,\R}$,
\item\llabel{trace} it holds that
$\limsup_{t\to0}\supnorm{u\hsparen{t,\cdot}-g}_\infty=0$,
\item\llabel{boundedness} it holds for all $t\in\hsbrackets{0,T}$, $x\in\R^d$ that
$\hsabs{u\hsparen{t,x}}\le e^{L_2t}\hsparen{L_4+tL_1}$,
and
\item\llabel{lipschitz} it holds for all $t\in\hsbrackets{0,T}$, $x,y\in\R^d$ that
$\hsabs{u\hsparen{t,x}-u\hsparen{t,y}}\le e^{L_2t}\hsparen{L_5+tL_3}\hsabs{x-y}$\ifnocf.
\end{enumerate}
\cfout[.]
\end{athm}
\begin{aproof}
Throughout this proof let $D=\hsopenclosed{0,T}\times\R^d$, let $\lambda=\max\hsset{1,16\hsparen{L_2}^2}$,
let $\mathcal X\subseteq\R^D$ satisfy
\begin{multline}\llabel{space}
 \mathcal X=\hsset{w=\hsparen{w\hsparen{t,x}}_{\hsparen{t,x}\in D}
 \in\hsset{v\in\R^D\colon\hsparen{\forall\,t\in\hsopenclosed{0,T}\colon v\hsparen{t,\cdot}\in C^1\hsparen{\R^d,\R}}}\\
 \colon w\text{ and }\grad[x]{w}\text{ are bounded and measurable}},
\end{multline}
let $\mathfrak d\colon\mathcal X\times\mathcal X\to\hsclosedopen{0,\infty}$ satisfy for all
$w=\hsparen{w\hsparen{t,x}}_{\hsparen{t,x}\in D}$,
$v=\hsparen{v\hsparen{t,x}}_{\hsparen{t,x}\in D}\in\mathcal X$ that
\begin{equation}\llabel{metric}
 \mathfrak d\hsparen{w,v}=\sup_{\hsparen{s,y}\in D}
 e^{-\lambda s}\hsparen{\hsabs{w\hsparen{s,y}-v\hsparen{s,y}}+
 \hsabs{\hsparen{\grad[x]{w}}\hsparen{s,y}-\hsparen{\grad[x]{v}}\hsparen{s,y}}},
\end{equation}
for every $v=\hsparen{v\hsparen{t,x}}_{\hsparen{t,x}\in D}\in\mathcal X$
let $k_v\colon D\to\R$ satisfy for all $\hsparen{t,x}\in D$ that
\begin{equation}\llabel{source}
 k_v\hsparen{t,x}=\spacetimeextension{F}\hsparen[\big]{t,x,\hsparen{v\hsparen{t,x},\hsparen{\grad[x]{v}}\hsparen{t,x}}},
\end{equation}
and let $\Psi\colon\mathcal X\to\R^D$ satisfy for all $v\in\mathcal X$, $\hsparen{t,x}\in D$ that
\begin{equation}\llabel{iteration}
 \Psi\hsparen{v}\hsparen{t,x}=\hsparen{\heatP_tg}\hsparen{x}+\heatJ_{k_v}\hsparen{t,x}\ifnocf.
\end{equation}
\cfload[.]
\startnewargseq
\argument{\lref{data}; \lref{space}; \lref{source};
}{that for all $v=\hsparen{v\hsparen{t,x}}_{\hsparen{t,x}\in D}\in\mathcal X$ it holds that $k_v$ is measurable and that
\begin{equation}\llabel{source-bound}
 \supnorm{k_v}_\infty\le L_1+L_2\hsparen{\supnorm{v}_\infty+\supnorm{\grad[x]{v}}_\infty}<\infty\dott
\end{equation}}
\argument{\lref{spatial-data}; \lref{iteration}; \lref{source-bound};
 \cref{lem:analytic:heat-h.gaussian,lem:analytic:heat-h.lipschitz,lem:analytic:heat-h.potential-smoothness,lem:analytic:heat-h.value,lem:analytic:heat-h.spatial-gradient} in \cref{lem:analytic:heat-h};
 the mean value theorem;
}{that for all $v\in\mathcal X$, $t\in\hsopenclosed{0,T}$ it holds that
\begin{equation}\llabel{iterate-bounds}
 \supnorm{\Psi\hsparen{v}}_\infty\le L_4+T\supnorm{k_v}_\infty
 \qquad\text{and}\qquad
 \lipconstant\hsparen{\Psi\hsparen{v}\hsparen{t,\cdot}}
 \le L_5+2\sqrt{T/\pi}\supnorm{k_v}_\infty\dott
\end{equation}}
\argument{\lref{spatial-data}; \lref{iteration}; \lref{source-bound};
 \cref{lem:analytic:heat-h.smoothness,lem:analytic:heat-h.gaussian,lem:analytic:heat-h.potential-smoothness,lem:analytic:heat-h.continuous} in \cref{lem:analytic:heat-h};
 the dominated convergence theorem;
}{that \llabel{iterate-regularity}for all $v\in\mathcal X$, $t\in\hsopenclosed{0,T}$ it holds that
 $\Psi\hsparen{v}\in C\hsparen{D,\R}$ and $\Psi\hsparen{v}\hsparen{t,\cdot}\in C^1\hsparen{\R^d,\R}$\dott}
\argument{\lref{space}; \lref{iterate-bounds}; \lref{iterate-regularity};
 the fact that for all $f=\hsparen{f\hsparen{t,x}}_{\hsparen{t,x}\in D}\in C\hsparen{D,\R}$ with
 $\forall\,t\in\hsopenclosed{0,T}\colon f\hsparen{t,\cdot}\in C^1\hsparen{\R^d,\R}$ it holds that $\grad[x]{f}$ is measurable;
}{that
\begin{equation}\llabel{self-map}
 \Psi\hsparen{\mathcal X}\subseteq\mathcal X\dott
\end{equation}}
\argument{\lref{data}; \lref{metric}; \lref{source}; \lref{iteration}; \lref{self-map};
 \cref{lem:analytic:heat-h.value,lem:analytic:heat-h.spatial-gradient} in \cref{lem:analytic:heat-h};
 the fact that for all $r\in\hsopenclosed{0,T}$, $w,v\in\mathcal X$ it holds that
 $\supnorm{k_w\hsparen{r,\cdot}-k_v\hsparen{r,\cdot}}_\infty\le L_2e^{\lambda r}\mathfrak d\hsparen{w,v}$;
 the fact that
 \begin{equation}\llabel{weighted-integral}
  \int_0^\infty e^{-\lambda r}\hsparen{1+\hsparen{\pi r}^{-1/2}}\dd r
  =\lambda^{-1}+\lambda^{-1/2}
  \qquad\text{and}\qquad L_2\hsparen{\lambda^{-1}+\lambda^{-1/2}}\le\tfrac12
 \end{equation};
}{that for all $w,v\in\mathcal X$ it holds that
\begin{equation}\llabel{contraction}
 \mathfrak d\hsparen{\Psi\hsparen{w},\Psi\hsparen{v}}\le\tfrac12\mathfrak d\hsparen{w,v}\dott
\end{equation}}
\argument{\lref{space}; \lref{metric};
 the fundamental theorem of calculus;
}{that \llabel{complete}$\hsparen{\mathcal X,\mathfrak d}$ is a complete metric space\dott}
\argument{\lref{self-map}; \lref{contraction}; \lref{complete}; the fact that $0\in\mathcal X$;
 the Banach fixed point theorem;
}{that there exists a unique $w=\hsparen{w\hsparen{t,x}}_{\hsparen{t,x}\in D}\in\mathcal X$ which satisfies that
\begin{equation}\llabel{fixed-point}
 \Psi\hsparen{w}=w\dott
\end{equation}}
In the following let $u=\hsparen{u\hsparen{t,x}}_{\hsparen{t,x}\in\hsbrackets{0,T}\times\R^d}\colon\hsbrackets{0,T}\times\R^d\to\R$
satisfy for all $t\in\hsbrackets{0,T}$, $x\in\R^d$ that
\begin{equation}\llabel{extension}
 u\hsparen{t,x}=\begin{cases}
 g\hsparen{x}&\colon t=0\\
 w\hsparen{t,x}&\colon t>0\ifnocf.
 \end{cases}
\end{equation}
\cfload[.]
\startnewargseq
\argument{\lref{iteration}; \lref{fixed-point}; \lref{extension};
}{that for all $t\in\hsbrackets{0,T}$, $x\in\R^d$ it holds that
\begin{equation}\llabel{mild-formula}
 u\hsparen{t,x}=\hsparen{\heatP_tg}\hsparen{x}+\heatJ_{k_w}\hsparen{t,x}\dott
\end{equation}}
\argument{\lref{spatial-data}; \lref{source-bound}; \lref{mild-formula};
 \cref{lem:analytic:heat-h.value} in \cref{lem:analytic:heat-h};
 the Cauchy--Schwarz inequality;  the fact that for all $t\in\hsparen{0,\infty}$ it holds that
 \begin{equation}\llabel{second-moment}
  \int_{\R^d}\hsabs{z}^2\hsparen{4\pi t}^{-d/2}\exp\hsparen{-\hsabs{z}^2/\hsparen{4t}}\dd z=2dt
 \end{equation}
}{that for all $t\in\hsbrackets{0,T}$ it holds that
\begin{equation}\llabel{trace-bound}
 \supnorm{u\hsparen{t,\cdot}-g}_\infty\le L_5\sqrt{2dt}+t\supnorm{k_w}_\infty\dott
\end{equation}}
\argument{\lref{space}; \lref{source}; \lref{extension}; \lref{mild-formula}; \lref{trace-bound};
 \cref{lem:analytic:heat-h.continuous} in \cref{lem:analytic:heat-h}; the dominated convergence theorem;
}{\lref{solution,trace}\dott}
\startnewargseq
\argument{\lref{data}; \lref{spatial-data}; \lref{solution}; \cref{lem:analytic:comparison-h};
}{\lref{uniqueness}\dott}
\startnewargseq
\argument{
 \cref{lem:analytic:heat-h.gradient} in \cref{lem:analytic:heat-h}; the mean value theorem; the fact that for all $r,s\in\hsclosedopen{0,\infty}$, $x,y\in\R^d$ and all bounded and measurable $b\colon\R^d\to\R$ it holds that
 \begin{equation}\llabel{semigroup}
  \hsparen[\big]{\heatP_r\hsparen{\hsparen{\heatP_s b}\hsparen{x+\cdot}}}\hsparen{y}
  =\hsparen{\heatP_{r+s}b}\hsparen{x+y}
 \end{equation}
}{that for all $r\in\hsparen{0,\infty}$, $x,y\in\R^d$ and all bounded and measurable $b\colon\R^d\to\R$ it holds that
\begin{equation}\llabel{gradient-holder}
 \begin{aligned}
 \hsabs{\hsparen{\grad{\heatP_r b}}\hsparen{x}-\hsparen{\grad{\heatP_r b}}\hsparen{y}}
 &\le 2\supnorm{b}_\infty\min\hsset{\hsparen{\pi r}^{-1/2},\hsparen{\pi r}^{-1}\hsabs{x-y}}\\
 &\le 2\supnorm{b}_\infty\hsparen{\pi r}^{-3/4}\hsabs{x-y}^{1/2}\dott
 \end{aligned}
\end{equation}}
\argument{\lref{source-bound}; \lref{mild-formula};
 \cref{lem:analytic:heat-h.gradient} in \cref{lem:analytic:heat-h};
 the fact that for all $h\in\hsparen{0,\infty}$ it holds that $\int_0^h\hsparen{\pi r}^{-1/2}\dd r=2\sqrt{h/\pi}$;
 the dominated convergence theorem;
}{that $\grad[x]{w}\in C\hsparen{D,\R^d}$ and that for all $\hsparen{t,x}\in D$ it holds that
\begin{equation}\llabel{gradient-formula}
 \hsparen{\grad[x]{w}}\hsparen{t,x}=\hsparen{\grad{\heatP_t g}}\hsparen{x}
 +\int_0^t\hsparen{\grad{\heatP_{t-s} k_w\hsparen{s,\cdot}}}\hsparen{x}\dd s\dott
\end{equation}}
\argument{\lref{data}; \lref{spatial-data}; \lref{space}; \lref{source}; \lref{source-bound}; \lref{gradient-holder}; \lref{gradient-formula};
 the fact that for all $t\in\hsopenclosed{0,T}$ it holds that $\int_0^t r^{-3/4}\dd r=4t^{1/4}$;
 the mean value theorem;
}{that $k_w\in C\hsparen{D,\R}$ and that for all $a\in\hsparen{0,T}$ it holds that
\begin{equation}\llabel{source-holder}
 \sup_{t\in\hsbrackets{a,T},\,x,y\in\R^d,\,x\ne y}
 \frac{\hsabs{k_w\hsparen{t,x}-k_w\hsparen{t,y}}}{\hsabs{x-y}^{1/2}}<\infty\dott
\end{equation}}
\argument{\lref{source-bound}; \lref{mild-formula}; \lref{semigroup}; Fubini's theorem;
}{that for all $a,t\in\hsopenclosed{0,T}$, $x\in\R^d$ with $a<t$ it holds that
\begin{equation}\llabel{restart}
 u\hsparen{t,x}=\hsparen{\heatP_{t-a}u\hsparen{a,\cdot}}\hsparen{x}
 +\int_a^t\hsparen{\heatP_{t-s}k_w\hsparen{s,\cdot}}\hsparen{x}\dd s\dott
\end{equation}}
\argument{\lref{source-holder}; \lref{restart}; \cite[Chapter~1, Theorem~9]{friedman1964};
}{\lref{regularity}\dott}
In the following let $\mathbf{F}\colon\hsbrackets{0,T}\times\R^d\times\R^{d+1}\to\R$ satisfy for all
$t\in\hsbrackets{0,T}$, $x\in\R^d$, $z\in\R^{d+1}$ that
\begin{equation}\llabel{centered-nonlinearity}
 \mathbf{F}\hsparen{t,x,z}=\spacetimeextension{F}\hsparen{t,x,z}-\spacetimeextension{F}\hsparen{t,x,0}
\end{equation}
and for every $h\in\R^d$ let $\mathfrak F_h\colon\hsbrackets{0,T}\times\R^d\times\R^{d+1}\to\R$, $\mathbf{g}_h\colon\R^d\to\R$, and $\mathbf{u}_h\colon\hsbrackets{0,T}\times\R^d\to\R$ satisfy for all $t\in\hsbrackets{0,T}$, $x\in\R^d$, $z\in\R^{d+1}$ that
\begin{equation}\llabel{translations}
 \mathfrak F_h\hsparen{t,x,z}=\spacetimeextension{F}\hsparen{t,x+h,z},\qquad
 \mathbf{g}_h\hsparen{x}=g\hsparen{x+h},
 \qquad\text{and}\qquad \mathbf{u}_h\hsparen{t,x}=u\hsparen{t,x+h}\ifnocf.
\end{equation}
\cfload[.]
\startnewargseq
\argument{\lref{data}; \lref{spatial-data}; \lref{solution}; \lref{centered-nonlinearity}; \cref{lem:analytic:comparison-h};
 the fact that $\supnorm{\spacetimeextension{F}-\mathbf{F}}_\infty\le L_1$;
 the fact that $0$ is a \mildsolution\ solution of $\hsparen{\mathbf{F},0}$;
}{\lref{boundedness}\dott}
\startnewargseq
\argument{\lref{solution}; \lref{semigroup}; \lref{translations};
}{that \llabel{translated-solution}for all $h\in\R^d$ it holds that $\mathbf{u}_h$ is a \mildsolution\ solution of $\hsparen{\mathfrak F_h,\mathbf{g}_h}$\dott}
\argument{\lref{data}; \lref{spatial-data}; \lref{translations}; \lref{translated-solution}; \cref{lem:analytic:comparison-h};
 the fact that for all $h\in\R^d$ it holds that $\supnorm{\mathfrak F_h-\spacetimeextension{F}}_\infty\le L_3\hsabs{h}$ and $\supnorm{\mathbf{g}_h-g}_\infty\le L_5\hsabs{h}$;
}{\lref{lipschitz}\dott}
\end{aproof}

\subsection{Scalar Picard iteration}
\label{sec:analytic:picard}

\begin{athm}{lemma}{lem:analytic:picard-h}
Let $d\in\N$, $T\in\hsparen{0,\infty}$, $L_1,L_2,L_3,L_4,R,A\in\R$,
$t\in\hsbrackets{0,T}$, $x\in\R^d$ satisfy
$R=\hsparen{\hsparen{L_3+TL_1}^2+\hsparen{L_4+2L_1\hsparen{T/\pi}^{1/2}}^2}^{1/2}$ and
$A=\max\hsset{1,L_2\hsparen{\sqrt\pi T+\sqrt T}}$,
let $\Phi\in C\hsparen{\R^{d+1},\R}\cup C\hsparen{\hsbrackets{0,T}\times\R^d\times\R^{d+1},\R}$,
$g\in C^\infty\hsparen{\R^d,\R}$ satisfy for all $s\in\hsbrackets{0,T}$ that
$\spacetimeextension{\Phi}\hsparen{s,\cdot,\cdot}\in C^\infty\hsparen{\R^{2d+1},\R}$,
assume for all $\alpha\in\hsparen{\N_0}^{2d+1}$, $\beta\in\hsparen{\N_0}^d$ that
\begin{equation}\llabel{derivatives}
 \textstyle \hsparen[\big]{\sup_{s\in\hsbrackets{0,T}}\supnorm{\partial^\alpha\hsbrackets{\spacetimeextension{\Phi}\hsparen{s,\cdot,\cdot}}}_\infty}
 +\supnorm{\partial^\beta g}_\infty<\infty,
\end{equation}
assume for all $s\in\hsbrackets{0,T}$, $y\in\R^d$ that
\begin{equation}\llabel{data}
 \supnorm{\spacetimeextension{\Phi}}_\infty\le L_1,\qquad
 \lipconstant\hsparen{\spacetimeextension{\Phi}\hsparen{s,y,\cdot}}\le L_2,\qquad
 \supnorm{g}_\infty\le L_3,
 \qquad\text{and}\qquad
 \lipconstant\hsparen{g}\le L_4,
\end{equation}
let $u=\hsparen{u\hsparen{s,y}}_{\hsparen{s,y}\in\hsbrackets{0,T}\times\R^d}
\colon\hsbrackets{0,T}\times\R^d\to\R$ be a \mildsolution\ solution of $\hsparen{\Phi,g}$,
for every $j\in\N_0$ let $v_j=\hsparen{v_j\hsparen{s,y}}_{\hsparen{s,y}\in\hsbrackets{0,T}\times\R^d}
\colon\hsbrackets{0,T}\times\R^d\to\R$ be measurable,
assume $v_0=0$, and assume for all $j\in\N$, $s\in\hsbrackets{0,T}$, $y\in\R^d$ that
$v_{j-1}\hsparen{s,\cdot}\in C^1\hsparen{\R^d,\R}$ and
\begin{equation}\llabel{recursion}
 v_j\hsparen{s,y}=\hsparen{\heatP_sg}\hsparen{y}+\heatJ_{\spacetimeextension{\Phi}\hsparen{\cdot,\cdot,\hsparen{v_{j-1}\hsparen{\cdot,\cdot},\hsparen{\grad[y]{v_{j-1}}}\hsparen{\cdot,\cdot}}}}\hsparen{s,y}\ifnocf.
\end{equation}
\cfload[.]
Then
\begin{enumerate}[label=(\roman*)]
\item\llabel{radius} it holds for all $j\in\N_0$ that
$\max\hsset{\hsabs{\hsparen{v_j\hsparen{t,x},\hsparen{\grad[y]{v_j}}\hsparen{t,x}}},
\hsabs{\hsparen{u\hsparen{t,x},\hsparen{\grad[y]{u}}\hsparen{t,x}}}}\le R$,
\item\llabel{mixed-pair} it holds for\footnote{Note that for every $a\in\hsparen{0,\infty}$
it holds that $\Gamma\hsparen{a}=\int_0^\infty r^{a-1}e^{-r}\dd r$ (gamma function).} all $n\in\N$ that
\begin{equation}\llabel{pair-bound}
 \hsabs{\hsparen{\hsparen{v_n-u}\hsparen{t,x},\hsparen{\grad[y]{v_n}}\hsparen{t,x}-\hsparen{\grad[y]{u}}\hsparen{t,x}}}
 \le R\hsparen{L_2}^n\sum_{k=0}^n\binom nk\frac{T^{n-k/2}}{\Gamma\hsparen{1+n-k/2}},
\end{equation}
\item\llabel{mixed-value} it holds for all $n\in\N$ that
$\hsabs{v_n\hsparen{t,x}-u\hsparen{t,x}}
\le R\hsparen{L_2}^n\sum_{k=0}^{n-1}\binom{n-1}k\frac{T^{n-k/2}}{\Gamma\hsparen{1+n-k/2}}$,
and
\item\llabel{factorial} it holds for all $j\in\N_0$ that
\begin{equation}\llabel{factorial-bound}
 \hsabs{\hsparen{\hsparen{v_j-u}\hsparen{t,x},\hsparen{\grad[y]{v_j}}\hsparen{t,x}-\hsparen{\grad[y]{u}}\hsparen{t,x}}}
 \le \frac{\max\hsset{1,R}A^j}{\Gamma\hsparen{1+j/2}}.
\end{equation}
\end{enumerate}
\cfout
\end{athm}
\begin{aproof}
Throughout this proof let $h\colon\hsopenclosed{0,T}\times\R^d\to\R$ satisfy for all $s\in\hsopenclosed{0,T}$, $y\in\R^d$ that
$h\hsparen{s,y}=\spacetimeextension{\Phi}\hsparen{s,y,\hsparen{u\hsparen{s,y},\hsparen{\grad[y]{u}}\hsparen{s,y}}}$
and for every $j\in\N_0$ let $k_j\colon\hsopenclosed{0,T}\times\R^d\to\R$ satisfy for all $s\in\hsopenclosed{0,T}$, $y\in\R^d$ that
\begin{equation}\llabel{iterate-source}
 k_j\hsparen{s,y}=\spacetimeextension{\Phi}\hsparen{s,y,\hsparen{v_j\hsparen{s,y},\hsparen{\grad[y]{v_j}}\hsparen{s,y}}}\ifnocf.
\end{equation}
\cfload[.]
\startnewargseq
\argument{\lref{data}; \lref{iterate-source};
 the assumption that $u$ is a \mildsolution\ solution of $\hsparen{\Phi,g}$;
 the assumption that for all $j\in\N_0$ it holds that $v_j$ is measurable;
}{that for all $j\in\N_0$ it holds that $h$ and $k_j$ are measurable and that
\begin{equation}\llabel{source-bounds}
 \max\hsset{\supnorm{h}_\infty,\supnorm{k_j}_\infty}\le L_1\dott
\end{equation}}
\argument{\lref{recursion}; \lref{iterate-source};
 the assumption that $u$ is a \mildsolution\ solution of $\hsparen{\Phi,g}$;
}{that for all $j\in\N_0$, $s\in\hsbrackets{0,T}$, $y\in\R^d$ it holds that
\begin{equation}\llabel{representations}
 u\hsparen{s,y}=\hsparen{\heatP_sg}\hsparen{y}+\heatJ_h\hsparen{s,y}
 \qquad\text{and}\qquad
 v_{j+1}\hsparen{s,y}=\hsparen{\heatP_sg}\hsparen{y}+\heatJ_{k_j}\hsparen{s,y}\dott
\end{equation}}
\argument{\lref{representations}; the assumption that $v_0=0$;
}{that for all $j\in\N$ it holds that
\begin{equation}\llabel{initial-values}
 v_0\hsparen{0,\cdot}=0
 \qquad\text{and}\qquad
 v_j\hsparen{0,\cdot}=u\hsparen{0,\cdot}=g\dott
\end{equation}}
\argument{\lref{data}; \lref{source-bounds}; \lref{representations}; \lref{initial-values};
 the assumption that $v_0=0$;
 \cref{lem:analytic:heat-h.gaussian,lem:analytic:heat-h.lipschitz,lem:analytic:heat-h.value,lem:analytic:heat-h.spatial-gradient} in \cref{lem:analytic:heat-h};
 the fact that for all $s\in\hsopenclosed{0,T}$ it holds that $\int_0^s\hsparen{\pi\hsparen{s-r}}^{-1/2}\dd r=2\hsparen{s/\pi}^{1/2}$;
}{that for all $j\in\N_0$, $s\in\hsbrackets{0,T}$, $y\in\R^d$ it holds that
\begin{equation}\llabel{value-components}
 \max\hsset{\hsabs{v_j\hsparen{s,y}},\hsabs{u\hsparen{s,y}}}\le L_3+sL_1
\end{equation}
and
\begin{equation}\llabel{component-bounds}
 \max\hsset{\hsabs{\hsparen{\grad[y]{v_j}}\hsparen{s,y}},\hsabs{\hsparen{\grad[y]{u}}\hsparen{s,y}}}
 \le L_4+2L_1\hsparen{s/\pi}^{1/2}\dott
\end{equation}}
\argument{\lref{value-components}; \lref{component-bounds};
 the assumption that $R=\hsparen{\hsparen{L_3+TL_1}^2+\hsparen{L_4+2L_1\hsparen{T/\pi}^{1/2}}^2}^{1/2}$;
}{that for all $j\in\N_0$, $s\in\hsbrackets{0,T}$, $y\in\R^d$ it holds that
\begin{equation}\llabel{uniform-radius}
 \max\hsset[\big]{\hsabs{\hsparen{v_j\hsparen{s,y},\hsparen{\grad[y]{v_j}}\hsparen{s,y}}},
 \hsabs{\hsparen{u\hsparen{s,y},\hsparen{\grad[y]{u}}\hsparen{s,y}}}}\le R\dott
\end{equation}}
\argument{\lref{uniform-radius};}{\lref{radius}\dott}

In the following let $\mathcal B\subseteq\hsclosedopen{0,\infty}^{\hsopenclosed{0,T}}$ satisfy
\begin{equation}\llabel{integrands}
 \mathcal B=\hsset{f\in\hsclosedopen{0,\infty}^{\hsopenclosed{0,T}}\colon f\text{ is bounded and measurable}},
\end{equation}
for every $\alpha\in\hsparen{0,\infty}$ let $I_\alpha\colon\mathcal B\to\mathcal B$ satisfy for all $f\in\mathcal B$, $s\in\hsopenclosed{0,T}$ that
\begin{equation}\llabel{fractional-integral}
 \hsparen{I_\alpha f}\hsparen{s}=\hsbrackets{\Gamma\hsparen{\alpha}}^{-1}\int_0^s\hsparen{s-r}^{\alpha-1}f\hsparen{r}\dd r,
\end{equation}
for every $q\in\hsclosedopen{0,\infty}$ let $f_q\in\mathcal B$ satisfy for all $r\in\hsopenclosed{0,T}$ that
$f_q\hsparen{r}=\hsparen{\Gamma\hsparen{1+q}}^{-1}r^q$,
and for every $j\in\N_0$ let $\varepsilon_j\in\mathcal B$ satisfy for all $s\in\hsopenclosed{0,T}$ that
\begin{equation}\llabel{closed-majorant}
 \varepsilon_j\hsparen{s}=R\hsparen{L_2}^j\sum_{i=0}^j\binom ji s^{j-i/2}\hsbrackets{\Gamma\hsparen{1+j-i/2}}^{-1}
\end{equation}
and let $e_j\colon\hsopenclosed{0,T}\to\hsclosedopen{0,\infty}$ and $\eta_j\colon\hsopenclosed{0,T}\to\hsclosedopen{0,\infty}$ satisfy for all $s\in\hsopenclosed{0,T}$ that
$\eta_j\hsparen{s}=\sup_{y\in\R^d}\hsabs{v_j\hsparen{s,y}-u\hsparen{s,y}}$ and
\begin{equation}\llabel{errors}
 e_j\hsparen{s}=\sup_{y\in\R^d}
 \hsabs{\hsparen{v_j\hsparen{s,y}-u\hsparen{s,y},\hsparen{\grad[y]{v_j}}\hsparen{s,y}-\hsparen{\grad[y]{u}}\hsparen{s,y}}}\ifnocf.
\end{equation}
\cfload[.]
\startnewargseq
\argument{\lref{fractional-integral}; Euler's beta-integral formula;
}{that for all $\alpha\in\hsparen{0,\infty}$, $q\in\hsclosedopen{0,\infty}$, $s\in\hsopenclosed{0,T}$ it holds that
\begin{equation}\llabel{power-integral}
 \hsparen{I_\alpha f_q}\hsparen{s}
 =\frac{s^{\alpha+q}\int_0^1\hsparen{1-r}^{\alpha-1}r^q\dd r}{\Gamma\hsparen{\alpha}\Gamma\hsparen{1+q}}
 =\frac{s^{\alpha+q}}{\Gamma\hsparen{1+\alpha+q}}\dott
\end{equation}}
\argument{\lref{fractional-integral}; \lref{closed-majorant}; \lref{power-integral};
 the fact that for all $i,j\in\N$ with $i\le j$ it holds that
 $\binom{j}{i}+\binom{j}{i-1}=\binom{j+1}{i}$;
 the fact that $\Gamma\hsparen{1}=1$; the fact that $\Gamma\hsparen{1/2}=\sqrt\pi$;
}{that for all $j\in\N_0$, $s\in\hsopenclosed{0,T}$ it holds that $\varepsilon_0\hsparen{s}=R$ and
\begin{equation}\llabel{majorant}
 \varepsilon_{j+1}\hsparen{s}
 =L_2\hsparen{I_1\varepsilon_j+I_{1/2}\varepsilon_j}\hsparen{s}
 =L_2\int_0^s\hsbrackets{1+\hsparen{\pi\hsparen{s-r}}^{-1/2}}\varepsilon_j\hsparen{r}\dd r\dott
\end{equation}}
\argument{\lref{data}; \lref{iterate-source}; \lref{errors};
}{that for all $j\in\N_0$, $s\in\hsopenclosed{0,T}$, $y\in\R^d$ it holds that
\begin{equation}\llabel{coefficient-difference}
 \hsabs{k_j\hsparen{s,y}-h\hsparen{s,y}}\le L_2 e_j\hsparen{s}\dott
\end{equation}}
We claim that for all $j\in\N_0$, $s\in\hsopenclosed{0,T}$ it holds that
\begin{equation}\llabel{pair-majorant}
 e_j\hsparen{s}\le\varepsilon_j\hsparen{s}
 \le\frac{\max\hsset{1,R}A^j\hsparen{s/T}^{j/2}}{\Gamma\hsparen{1+j/2}}\ifnocf.
\end{equation}
\cfload[.]
We prove \lref{pair-majorant} by induction on $j\in\N_0$.
For the base case $j=0$ note that \lref{uniform-radius}, \lref{closed-majorant}, \lref{errors},
and the assumption that $v_0=0$ imply that for all $s\in\hsopenclosed{0,T}$ it holds that
\begin{equation}\llabel{induction-base}
 e_0\hsparen{s}\le R=\varepsilon_0\hsparen{s}\le \max\hsset{1,R}\ifnocf.
\end{equation}
\cfload[.]
This proves \lref{pair-majorant} in the base case $j=0$.
For the induction step we assume that there exists $\ell\in\N_0$ which satisfies for all $s\in\hsopenclosed{0,T}$ that
\begin{equation}\llabel{induction-hypothesis}
 e_\ell\hsparen{s}\le\varepsilon_\ell\hsparen{s}
 \le\frac{\max\hsset{1,R}A^\ell\hsparen{s/T}^{\ell/2}}{\Gamma\hsparen{1+\ell/2}}\ifnocf.
\end{equation}
\cfload[.]
\startnewargseq
\argument{\lref{source-bounds}; \lref{representations}; \lref{errors}; \lref{majorant}; \lref{coefficient-difference};
 \lref{induction-hypothesis};
 \cref{lem:analytic:heat-h.pair} in \cref{lem:analytic:heat-h};
}{that for all $s\in\hsopenclosed{0,T}$ it holds that
\begin{equation}\llabel{step-error}
 \begin{aligned}
 &e_{\ell+1}\hsparen{s}
 =\sup_{y\in\R^d}\hsabs{\hsparen[\big]{v_{\ell+1}\hsparen{s,y}-u\hsparen{s,y},
   \hsparen{\grad[y]{v_{\ell+1}}}\hsparen{s,y}-\hsparen{\grad[y]{u}}\hsparen{s,y}}}\\
 &=\sup_{y\in\R^d}\hsabs{\hsparen[\big]{\heatJ_{k_\ell-h}\hsparen{s,y},
   \hsparen{\grad{\heatJ_{k_\ell-h}\hsparen{s,\cdot}}}\hsparen{y}}}
 \le L_2\int_0^s\hsbrackets{1+\hsparen{\pi\hsparen{s-r}}^{-1/2}}\varepsilon_\ell\hsparen{r}\dd r
 =\varepsilon_{\ell+1}\hsparen{s}\dott
 \end{aligned}
\end{equation}}
\argument{\lref{fractional-integral}; \lref{power-integral}; \lref{majorant}; \lref{induction-hypothesis};
 the fact that $L_2\hsparen{\sqrt\pi T+\sqrt T}\le A$;
 the fact that for all $r\in\hsopenclosed{0,T}$ it holds that
 $1+\hsparen{\pi r}^{-1/2}\le\hsparen{\sqrt T+\pi^{-1/2}}r^{-1/2}$;
}{that for all $s\in\hsopenclosed{0,T}$ it holds that
\begin{equation}\llabel{step-factorial}
 \varepsilon_{\ell+1}\hsparen{s}
 \le L_2\hsparen{\sqrt\pi T+\sqrt T}\frac{\max\hsset{1,R}A^\ell\hsparen{s/T}^{\hsparen{\ell+1}/2}}{\Gamma\hsparen{1+\hsparen{\ell+1}/2}}
 \le\frac{\max\hsset{1,R}A^{\ell+1}\hsparen{s/T}^{\hsparen{\ell+1}/2}}{\Gamma\hsparen{1+\hsparen{\ell+1}/2}}\dott
\end{equation}}
\argument{\lref{step-error}; \lref{step-factorial};}{that for all $j\in\N_0$, $s\in\hsopenclosed{0,T}$ with
$\forall\,r\in\hsopenclosed{0,T}\colon e_j\hsparen{r}\le\varepsilon_j\hsparen{r}
\le \max\hsset{1,R}A^j\hsparen{r/T}^{j/2}/\Gamma\hsparen{1+j/2}$ it holds that
\begin{equation}\llabel{induction-step}
 e_{j+1}\hsparen{s}\le\varepsilon_{j+1}\hsparen{s}
 \le\frac{\max\hsset{1,R}A^{j+1}\hsparen{s/T}^{\hsparen{j+1}/2}}{\Gamma\hsparen{1+\hsparen{j+1}/2}}\dott
\end{equation}}
\argument{\lref{induction-base}; \lref{induction-step}; induction;
}{\lref{pair-majorant}\dott}
\startnewargseq
\argument{\lref{source-bounds}; \lref{representations}; \lref{fractional-integral}; \lref{errors}; \lref{coefficient-difference}; \lref{pair-majorant};
 \cref{lem:analytic:heat-h.value} in \cref{lem:analytic:heat-h};
}{that for all $j\in\N$, $s\in\hsopenclosed{0,T}$ it holds that
\begin{equation}\llabel{value-majorant}
 \begin{aligned}
 \eta_j\hsparen{s}
 &=\sup_{y\in\R^d}\hsabs{v_j\hsparen{s,y}-u\hsparen{s,y}}
 =\sup_{y\in\R^d}\hsabs{\heatJ_{k_{j-1}}\hsparen{s,y}-\heatJ_h\hsparen{s,y}}\\
 &=\sup_{y\in\R^d}\hsabs{\heatJ_{k_{j-1}-h}\hsparen{s,y}}
 \le L_2\int_0^s\varepsilon_{j-1}\hsparen{r}\dd r
 =L_2\hsparen{I_1\varepsilon_{j-1}}\hsparen{s}\dott
 \end{aligned}
\end{equation}}
\argument{\lref{closed-majorant}; \lref{power-integral}; \lref{value-majorant};
}{that for all $n\in\N$, $s\in\hsopenclosed{0,T}$ it holds that
\begin{equation}\llabel{value-polynomial}
 \eta_n\hsparen{s}
 \le R\hsparen{L_2}^n\sum_{i=0}^{n-1}\binom{n-1}i\frac{s^{n-i/2}}{\Gamma\hsparen{1+n-i/2}}
 \le R\hsparen{L_2}^n\sum_{i=0}^{n-1}\binom{n-1}i\frac{T^{n-i/2}}{\Gamma\hsparen{1+n-i/2}}\dott
\end{equation}}
\argument{\lref{initial-values}; \lref{errors}; \lref{value-polynomial};}{\lref{mixed-value}\dott}
\startnewargseq
\argument{\lref{initial-values}; \lref{uniform-radius}; \lref{closed-majorant}; \lref{errors}; \lref{pair-majorant};
 the fact that for all $j\in\N_0$, $s\in\hsopenclosed{0,T}$ it holds that $\varepsilon_j\hsparen{s}\le\varepsilon_j\hsparen{T}$;
}{\lref{mixed-pair,factorial}\dott}
\end{aproof}

\endgroup

\section{Exact nonlinear sampling with a moment exponent that decreases}
\label{sec:sampling}

In this section we study randomized telescoping sums for estimating $\mathbf H(\E[X])$ without bias, where $\mathbf H$ is a bounded Lipschitz continuous function and $X$ is a random vector.
In \hyperlink{page.\getpagerefnumber{lem:sample:exact}}{\cref*{lem:sample:exact}} below we bound the expected number of independent copies of $X$ needed to compute one realization of the estimator.
In \cref{lem:sample:modulus} below we show how to choose the level probabilities so that an $L^r$ bound for $X$, with $1<r\le 2$, yields an $L^p$ bound for the estimator with $p<r$ arbitrarily close to $r$.

\begingroup
\csname @cref@compressfalse\endcsname
\renewcommand{\creflastconjunction}{, and~}
\makeatletter\let\th@remark\th@plain\makeatother
\begin{athm}{definition}{def:tuple:concatenation}
Let $E$ be a set.
Then
\begin{enumerate}[label=(\roman*)]
\item\llabel{binary} for every $a,b\in\N$,
$\psi=\hsparen{\psi_1,\ldots,\psi_a}\in E^a$,
$\chi=\hsparen{\chi_1,\ldots,\chi_b}\in E^b$
we denote by $\psi\mathbin{\frown}\chi\in E^{a+b}$ the tuple given by
$\psi\mathbin{\frown}\chi=\hsparen{\psi_1,\ldots,\psi_a,\chi_1,\ldots,\chi_b}$,
\item\llabel{empty-set} for every $\psi\in\hsset{\varnothing}\cup\hsparen{\cup_{j=1}^{\infty}E^j}$ we denote by
$\psi\mathbin{\frown}\varnothing$ and $\varnothing\mathbin{\frown}\psi$ the sets given by
$\psi\mathbin{\frown}\varnothing=\varnothing\mathbin{\frown}\psi=\psi$,
and
\item\llabel{iterated} for every $b\in\N$,
$v_1,v_2,\ldots,v_b\in\hsset{\varnothing}\cup(\cup_{j=1}^{\infty}E^j)$
we denote by $\mathop{\frown}\nolimits_{k=1}^{0}v_k$,
$\mathop{\frown}\nolimits_{k=1}^{1}v_k,\ldots,\mathop{\frown}\nolimits_{k=1}^{b}v_k
\in\hsset{\varnothing}\cup\hsparen{\cup_{j=1}^{\infty}E^j}$
the sets which satisfy for all $\ell\in\hsset{1,2,\ldots,b}$ that
$\mathop{\frown}\nolimits_{k=1}^{0}v_k=\varnothing$ and
$\mathop{\frown}\nolimits_{k=1}^{\ell}v_k
=\hsparen[\big]{\mathop{\frown}\nolimits_{k=1}^{\ell-1}v_k}\mathbin{\frown}v_\ell$.
\end{enumerate}
\cfout
\end{athm}

\begin{athm}{definition}{def:cost:register}
Let $b\in\N_0$, let $\Omega$ and $D$ be sets,
let $\mathcal V_0=\hsset{\varnothing}$, for every $n\in\N$ let $\mathcal V_n=\R^n$,
for every $\alpha\in D$ let $k_\alpha,l_\alpha\in\N_0$,
let $U_\alpha\subseteq\mathcal V_{k_\alpha}$,
and let $F_\alpha\colon\Omega\times U_\alpha\to\mathcal V_{l_\alpha}$ and $c_\alpha\colon\Omega\times U_\alpha\to\hsbrackets{0,\infty}$ be functions,
let $\mathcal D=\hsparen{\hsparen{k_\alpha,l_\alpha,U_\alpha,F_\alpha,c_\alpha}}_{\alpha\in D}$,
let $\Lambda=\hsset{0}\cup\hsparen{\hsset{1}\times D}$,
for every $m\in\N$ let $R_m=\hsset{1,2,\ldots,m}$,
let $\mathcal I_{m,0}=J_{m,0}=\hsset{\varnothing}$,
for every $m,j\in\N$ let $\mathcal I_{m,j}=\hsparen{R_m}^j$,
for every $n\in\N_0$ let $Q_n=\hsset{0,1,\ldots,n}$,
for every $m,j\in\N$ let
$J_{m,j}\subseteq \hsparen{R_m}^j$ satisfy
\begin{equation}\llabel{register-distinct}
 J_{m,j}=\hsset{I=\hsparen{i_1,\ldots,i_j}\in \hsparen{R_m}^j\colon\#\hsset{r\in R_m\colon\exists\,s\in Q_j\backslash\hsset{0}\colon i_s=r}=j},
\end{equation}
for every $m\in\N$ let $\operatorname{sel}_{m,0}\colon\R^m\times\hsset{\varnothing}\to\hsset{\varnothing}$,
for every $m,j\in\N$ let $\operatorname{sel}_{m,j}\colon\R^m\times \hsparen{R_m}^j\to\R^j$
satisfy for\footnote{Note that for every set $E$, every set $K$, and every
$n\in\N$, $v=\hsparen{v_1,\ldots,v_n}\in E^n$, $w=\hsparen{w_j}_{j\in K}\in E^K$,
$i\in\hsset{1,2,\ldots,n}$, $k\in K$ it holds that $\coord{v}{i}=v_i$ and
$\coord{w}{k}=w_k$ (coordinates of tuples and indexed families).} all $x=\hsparen{x_1,\ldots,x_m}\in\R^m$, $I=\hsparen{i_1,\ldots,i_j}\in \hsparen{R_m}^j$, $s\in Q_j\backslash\hsset{0}$ that
$\operatorname{sel}_{m,0}\hsparen{x,\varnothing}=\varnothing$ and
\begin{equation}\llabel{register-selection}
 \coord{\operatorname{sel}_{m,j}\hsparen{x,I}}{s}=x_{i_s},
\end{equation}
for every $m\in\N$ let $\operatorname{rep}_{m,0}\colon\R^m\times\hsset{\varnothing}\times\hsset{\varnothing}\to\R^m$,
for every $m,j\in\N$ let $\operatorname{rep}_{m,j}\colon\R^m\times J_{m,j}\times\R^j\to\R^m$
satisfy for all $x=\hsparen{x_1,\ldots,x_m}\in\R^m$,
$H=\hsparen{h_1,h_2,\ldots,h_j}\in J_{m,j}$, $y=\hsparen{y_1,\ldots,y_j}\in\R^j$, $r\in R_m$ that
$\operatorname{rep}_{m,0}\hsparen{x,\varnothing,\varnothing}=x$ and
\begin{equation}\llabel{register-replacement}
 \coord{\operatorname{rep}_{m,j}\hsparen{x,H,y}}{r}
 =x_r+\sum_{s=1}^j\hsparen{y_s-x_r}\mathbf1_{\hsset{h_s}}\hsparen{r},
\end{equation}
for every $v\in\hsset{2,3,4}$ let $V_v=\R^2$, let $V_5=\R\times\hsparen{\R\backslash\hsset{0}}$,
for every $v\in\hsset{2,3,4,5}$ let $B_v\colon V_v\to\R$ satisfy for all $z=\hsparen{z_1,z_2}\in V_v$ that
\begin{equation}\llabel{register-arithmetic}
 B_v\hsparen{z}
 =\hsparen{z_1+z_2}\mathbf1_{\hsset{2}}\hsparen{v}
 +\hsparen{z_1-z_2}\mathbf1_{\hsset{3}}\hsparen{v}
 +z_1z_2\,\mathbf1_{\hsset{4}}\hsparen{v}
 +\frac{z_1\,\mathbf1_{\hsset{5}}\hsparen{v}}{z_2+\mathbf1_{\hsset{0}}\hsparen{z_2}},
\end{equation}
let $\mathcal U=\R\cup D\cup\hsset{\varnothing}\cup\bigcup_{j=1}^\infty\hsparen{\N_0}^j$,
for every $m,n\in\N$ let $\mathfrak I_{m,n}\subseteq\bigcup_{r=1}^\infty\mathcal U^r$ satisfy
\begin{equation}\llabel{register-instructions}
\begin{split}
 \mathfrak I_{m,n}
 ={}&\hsparen{\hsset{0}\times R_m\times\R\times Q_n}
 \cup\hsparen{\hsset{1}\times \hsparen{R_m}^2\times Q_n}
 \cup\hsparen{\hsset{2,3,4,5}\times \hsparen{R_m}^3\times Q_n}\\
 &\cup\hsparen{\hsset{6}\times \hsparen{R_m}^2\times \hsparen{Q_n}^2}
 \cup\bigcup_{\alpha\in D}\hsparen{\hsset{7}\times\hsset{\alpha}\times\mathcal I_{m,k_\alpha}\times J_{m,l_\alpha}\times Q_n},
\end{split}
\end{equation}
and let $\Theta_{m,n}\subseteq
\hsparen{\mathfrak I_{m,n}\times\Omega\times\R^m}
\times\hsparen{Q_n\times\R^m\times\hsbrackets{0,\infty}\times\Lambda}$ satisfy
\begin{equation}\llabel{register-transition}
\begin{aligned}
&\Theta_{m,n}={}
 \hsbrackets[\Bigg]{\bigcup_{\substack{r\in R_m,\ a\in\R,\ q\in Q_n\\\omega\in\Omega,\ x=\hsparen{x_1,\ldots,x_m}\in\R^m}}
 \hsset{\hsparen{\hsparen{\hsparen{0,r,a,q},\omega,x},
  \hsparen{q,\operatorname{rep}_{m,1}\hsparen{x,\hsparen{r},\hsparen{a}},0,0}}}}\\
&\cup
 \hsbrackets[\Bigg]{\bigcup_{\substack{r,s\in R_m,\ q\in Q_n\\\omega\in\Omega,\ x=\hsparen{x_1,\ldots,x_m}\in\R^m}}
 \hsset{\hsparen{\hsparen{\hsparen{1,r,s,q},\omega,x},
  \hsparen{q,\operatorname{rep}_{m,1}\hsparen{x,\hsparen{r},\hsparen{x_s}},0,0}}}}\\
&\cup
 \hsbrackets[\Bigg]{\bigcup_{\substack{v\in\hsset{2,3,4,5},\ r,s,t\in R_m,\ q\in Q_n\\
 \omega\in\Omega,\ x=\hsparen{x_1,\ldots,x_m}\in\R^m,\ \hsparen{x_s,x_t}\in V_v}}
 \hsset{\hsparen{\hsparen{\hsparen{v,r,s,t,q},\omega,x},
  \hsparen{q,\operatorname{rep}_{m,1}\hsparen{x,\hsparen{r},\hsparen{B_v\hsparen{x_s,x_t}}},1,0}}}}\\
&\cup
 \hsbrackets[\Bigg]{\bigcup_{\substack{r,s\in R_m,\ q_1,q_2\in Q_n\\\omega\in\Omega,\ x=\hsparen{x_1,\ldots,x_m}\in\R^m}}
 \hsset{\hsparen{\hsparen{\hsparen{6,r,s,q_1,q_2},\omega,x},
  \hsparen{q_1+\hsparen{q_2-q_1}\mathbf1_{\hsparen{0,\infty}}\hsparen{x_r-x_s},x,1,0}}}}\\
&\cup
 \bigcup_{\substack{\alpha\in D,\ I\in\mathcal I_{m,k_\alpha},\ H\in J_{m,l_\alpha},\ q\in Q_n\\
 \omega\in\Omega,\ x=\hsparen{x_1,\ldots,x_m}\in\R^m,\ \operatorname{sel}_{m,k_\alpha}\hsparen{x,I}\in U_\alpha}}
 \hsset[\bigg]{\hsparen[\bigg]{\hsparen{\hsparen{7,\alpha,I,H,q},\omega,x},\\[-2pt]
&\qquad
 \hsparen[\big]{q,\operatorname{rep}_{m,l_\alpha}
 \hsparen{x,H,F_\alpha\hsparen{\omega,\operatorname{sel}_{m,k_\alpha}\hsparen{x,I}}},
 c_\alpha\hsparen{\omega,\operatorname{sel}_{m,k_\alpha}\hsparen{x,I}},\hsparen{1,\alpha}}
 }},
\end{aligned}
\end{equation}
let $\mathfrak P\subseteq
\hsset{\Omega}\times\hsset{\mathcal D}\times\N^2\times\hsset b\times\hsparen{\hsset{\varnothing}\cup\bigcup_{j=1}^{\infty}\hsparen{\N_0}^j}
\times\bigcup_{m=1}^\infty\bigcup_{n=1}^\infty\hsparen{\mathfrak I_{m,n}}^n$ satisfy
\begin{equation}\llabel{register-programs}
 \mathfrak P=
 \bigcup_{m=1}^\infty\bigcup_{n=1}^\infty
 \hsparen{\hsset{\Omega}\times\hsset{\mathcal D}\times\hsset m\times\hsset n\times\hsset b
 \times\mathcal I_{m,b}\times\hsparen{\mathfrak I_{m,n}}^n},
\end{equation}
for every $m,n,L\in\N$ let
$E_{m,n,L}=\hsset L\times\hsparen{Q_n}^{Q_L}\times\hsparen{\R^m}^{Q_L}
 \times\hsbrackets{0,\infty}^{Q_{L-1}}\times\Lambda^{Q_{L-1}}$,
and let $\operatorname{Run}\colon\mathfrak P\times\Omega\to
\mathcal P\hsparen{\bigcup_{m=1}^\infty\bigcup_{n=1}^\infty\bigcup_{L=1}^\infty E_{m,n,L}}$
satisfy for all $P=\hsparen{\Omega,\mathcal D,m,n,b,K,\hsparen{\iota_1,\iota_2,\ldots,\iota_n}}\in\mathfrak P$,
$\omega\in\Omega$ that
\begin{equation}\llabel{register-runs}
\begin{split}
 &\operatorname{Run}\hsparen{P,\omega}
 =\bigcup_{L=1}^\infty\hsset[\bigg]{\hsparen{L,p,x,d,t}\in E_{m,n,L}\colon
 \hsparen{p\hsparen{0}=1}\land\hsparen{x\hsparen{0}=0}
 \land\hsparen{p\hsparen{L}=0}\\
 &\quad\land\hsparen[\bigg]{\forall\,r\in Q_{L-1}\colon
 \hsparen{p\hsparen{r}\in R_n}\land
 \hsparen[\big]{\hsparen{\hsparen{\iota_{p\hsparen{r}},\omega,x\hsparen{r}},
 \hsparen{p\hsparen{r+1},x\hsparen{r+1},d\hsparen{r},t\hsparen{r}}}\in\Theta_{m,n}}}}\ifnocf.
\end{split}
\end{equation}
\cfload[.]
Then
\begin{enumerate}[label=(\roman*)]
\item\llabel{program-space} we denote by
$\operatorname{Prog}\hsparen{\Omega,\mathcal D,b}$ the set given by
$\operatorname{Prog}\hsparen{\Omega,\mathcal D,b}
=\hsset{P\in\mathfrak P\colon
 \hsparen{\forall\,\omega\in\Omega\colon\#\operatorname{Run}\hsparen{P,\omega}=1}}$,
\item\llabel{output} we denote by
$\operatorname{Out}\colon\operatorname{Prog}\hsparen{\Omega,\mathcal D,b}\times\Omega\to\mathcal V_b$
the function which satisfies for all
$P=\hsparen{\Omega,\mathcal D,m,n,b,K,\iota}\in\operatorname{Prog}\hsparen{\Omega,\mathcal D,b}$,
$\omega\in\Omega$, $\hsparen{L,p,x,d,t}\in\operatorname{Run}\hsparen{P,\omega}$ that
$\operatorname{Out}\hsparen{P,\omega}=\operatorname{sel}_{m,b}\hsparen{x\hsparen{L},K}$,
\item\llabel{calls} we denote by
$\operatorname{Calls}\colon\operatorname{Prog}\hsparen{\Omega,\mathcal D,b}\times\mathcal P\hsparen{\Lambda}\times\Omega\to\N_0$
the function which satisfies for all
$P\in\operatorname{Prog}\hsparen{\Omega,\mathcal D,b}$, $E\in\mathcal P\hsparen{\Lambda}$,
$\omega\in\Omega$, $\hsparen{L,p,x,d,t}\in\operatorname{Run}\hsparen{P,\omega}$ that
$\operatorname{Calls}\hsparen{P,E,\omega}=\sum_{r=0}^{L-1}\mathbf1_E\hsparen{t\hsparen{r}}$,
\item\llabel{cost} we denote by
$\operatorname{Cost}\colon\operatorname{Prog}\hsparen{\Omega,\mathcal D,b}\times\mathcal P\hsparen{\Lambda}\times\Omega\to\hsbrackets{0,\infty}$
the function which satisfies for all
$P\in\operatorname{Prog}\hsparen{\Omega,\mathcal D,b}$, $E\in\mathcal P\hsparen{\Lambda}$,
$\omega\in\Omega$, $\hsparen{L,p,x,d,t}\in\operatorname{Run}\hsparen{P,\omega}$ that
$\operatorname{Cost}\hsparen{P,E,\omega}=\sum_{r\in Q_{L-1},\,t\hsparen{r}\in E}d\hsparen{r}$,
\item\llabel{transition-model} for every $m,n\in\N$ we denote by
$\operatorname{Register}\hsparen{\Omega,\mathcal D,m,n}$ the pair given by
$\operatorname{Register}\hsparen{\Omega,\mathcal D,m,n}
=\hsparen{\mathfrak I_{m,n},\Theta_{m,n}}$,
and
\item\llabel{input-runs} we denote by
$\operatorname{RunInput}\colon\bigcup_{P\in\mathfrak P}\hsparen{\hsset{P}\times\R^{P_3}\times\Omega}
\to\mathcal P\hsparen{\bigcup_{m=1}^{\infty}\bigcup_{n=1}^{\infty}\bigcup_{L=1}^{\infty}E_{m,n,L}}$
the function which satisfies for all
$P=\hsparen{\Omega,\mathcal D,m,n,b,K,\hsparen{\iota_1,\iota_2,\ldots,\iota_n}}\in\mathfrak P$,
$z\in\R^m$, $\omega\in\Omega$ that
\begin{equation}\llabel{register-input-runs}
\begin{split}
 &\operatorname{RunInput}\hsparen{P,z,\omega}
 =\bigcup_{L=1}^{\infty}\hsset[\bigg]{\hsparen{L,p,x,d,t}\in E_{m,n,L}\colon
 \hsparen{p\hsparen{0}=1}\land\hsparen{x\hsparen{0}=z}
 \land\hsparen{p\hsparen{L}=0}\\
 &\land\hsparen[\bigg]{\forall\,r\in Q_{L-1}\colon
 \hsparen{p\hsparen{r}\in R_n}\land
 \hsparen[\big]{\hsparen{\hsparen{\iota_{p\hsparen{r}},\omega,x\hsparen{r}},
 \hsparen{p\hsparen{r+1},x\hsparen{r+1},d\hsparen{r},t\hsparen{r}}}\in\Theta_{m,n}}}}.
\end{split}
\end{equation}
\end{enumerate}
\cfout
\end{athm}

\begin{athm}{setting}{set:cost:work}
Let $\mathsf{charge}\colon\N_0\cap\hsbrackets{0,10}\to\R$
satisfy for all $x\in\N_0\cap\hsbrackets{0,10}$ that
$\mathsf{charge}\hsparen{x}=\mathbf1_{\hsbrackets{3,10}}\hsparen{x}$,
let $\mathsf{Trace}=\hsparen{\bigcup_{n=1}^{\infty}\hsbrackets{0,\infty}^n}\cup\hsset{\varnothing,\infty}$,
let $\diamond\colon\mathsf{Trace}\times\mathsf{Trace}\to\mathsf{Trace}$
satisfy for all $s\in\mathsf{Trace}$, $n,m\in\N$,
$a=\hsparen{a_1,\ldots,a_n}\in\hsbrackets{0,\infty}^n$,
$b=\hsparen{b_1,\ldots,b_m}\in\hsbrackets{0,\infty}^m$, that
\begin{equation}\llabel{trace-concatenation}
 a\diamond b=a\mathbin{\tupleconcat}b,
 \qquad
 \varnothing\diamond s=s\diamond\varnothing=s,
 \qquad\text{and}\qquad
 \infty\diamond s=s\diamond\infty=\infty,
\end{equation}
let $\mathsf{Procedure}$ be a set,
let $\mathcal V_0=\hsset{\varnothing}$, for every $n\in\N$ let $\mathcal V_n=\R^n$,
for every $p\in\mathsf{Procedure}$ let $\mathsf{Input}_p$ and $\mathsf{Seed}_p$ be sets,
let $\mathsf{Reg}_p,\mathsf{Lines}_p\in\N$, $\mathsf{OutDim}_p\in\N_0$, $\mathsf{Dim}_p\in\N_0\cap\hsbrackets{0,\mathsf{Reg}_p}$,
let $\mathsf{Oracle}_p$ be a set,
for every $\alpha\in\mathsf{Oracle}_p$ let $\mathsf{arity}_{\hsparen{p,\alpha}},\mathsf{width}_{\hsparen{p,\alpha}}\in\N_0$,
let $\mathsf{domain}_{\hsparen{p,\alpha}}\subseteq\mathcal V_{\mathsf{arity}_{\hsparen{p,\alpha}}}$,
and let $\mathsf{value}_{\hsparen{p,\alpha}}\colon\mathsf{Seed}_p\times \mathsf{domain}_{\hsparen{p,\alpha}}\to\mathcal V_{\mathsf{width}_{\hsparen{p,\alpha}}}$
and $\mathsf{tariff}_{\hsparen{p,\alpha}}\colon\mathsf{Seed}_p\times \mathsf{domain}_{\hsparen{p,\alpha}}\to\hsbrackets{0,\infty}$ be functions,
let
\begin{equation}\llabel{oracle-data}
 \mathsf{Data}_p
 =\hsparen{\mathsf{arity}_{\hsparen{p,\alpha}},\mathsf{width}_{\hsparen{p,\alpha}},\mathsf{domain}_{\hsparen{p,\alpha}},\mathsf{value}_{\hsparen{p,\alpha}},\mathsf{tariff}_{\hsparen{p,\alpha}}}_{\alpha\in\mathsf{Oracle}_p},
\end{equation}
for every $m,N\in\N$ let $\mathsf{Model}_{p,m,N}=\registermodel\hsparen{\mathsf{Seed}_p,\mathsf{Data}_p,m,N}$,
let $\mathsf{Machine}_p=\mathsf{Model}_{p,\mathsf{Reg}_p,\mathsf{Lines}_p}$,
let $\mathsf{Code}_p=\hsparen{\mathsf{op}_{p,1},\ldots,\mathsf{op}_{p,\mathsf{Lines}_p}}\in\hsparen{\coord{\mathsf{Machine}_p}{1}}^{\mathsf{Lines}_p}$,
let $\mathsf{Return}_p\in\mathcal V_{\mathsf{OutDim}_p}$ satisfy for all $j\in\hsset{k\in\N\colon k\le\mathsf{OutDim}_p}$ that
$\coord{\mathsf{Return}_p}{j}\in\N\cap\hsbrackets{1,\mathsf{Reg}_p}$,
let $\mathsf{State}_p\subseteq\hsparen{\N_0\cap\hsbrackets{0,\mathsf{Lines}_p}}\times\R^{\mathsf{Reg}_p}\times\mathsf{Seed}_p$,
let $\mathsf{Halt}_p=\mathsf{State}_p\cap\hsparen{\hsset{0}\times\R^{\mathsf{Reg}_p}\times\mathsf{Seed}_p}$,
assume $\mathsf{Input}_p\subseteq\mathcal V_{\mathsf{Dim}_p}$,
let $\mathsf{initial}_p\colon\mathsf{Input}_p\times\mathsf{Seed}_p\to\mathsf{State}_p$
satisfy for all $x\in\mathsf{Input}_p$, $\omega\in\mathsf{Seed}_p$ that
\begin{equation}\llabel{input-loading}
 \mathsf{initial}_p\hsparen{x,\omega}
 =\hsparen[\Big]{1,x\mathbin{\tupleconcat}\mathop{\tupleconcat}\nolimits_{j=1}^{\mathsf{Reg}_p-\mathsf{Dim}_p}\hsparen{0},\omega},
\end{equation}
let $\mathsf{step}_p\colon\mathsf{State}_p\to\mathsf{State}_p\times\hsbrackets{0,\infty}$
satisfy for all $z\in\mathsf{Halt}_p$ that $\mathsf{step}_p\hsparen{z}=\hsparen{z,0}$,
assume for all $z=\hsparen{r,v,\omega}\in\mathsf{State}_p\backslash\mathsf{Halt}_p$ that
\begin{equation}\llabel{register-transition}
 \begin{gathered}
 \exists\,s\in\N_0\cap\hsbrackets{0,\mathsf{Lines}_p},\ x\in\R^{\mathsf{Reg}_p},\ q\in\hsbrackets{0,\infty},\
 t\in\hsset{0}\cup\hsparen{\hsset{1}\times\mathsf{Oracle}_p}\colon\\
 \hsparen{\hsparen{\hsparen{\mathsf{op}_{p,r},\omega,v},\hsparen{s,x,q,t}}\in\coord{\mathsf{Machine}_p}{2}}
 \land\hsparen{\mathsf{step}_p\hsparen{z}=\hsparen{\hsparen{s,x,\omega},q}},
 \end{gathered}
\end{equation}
let $\mathsf{path}_p\colon\mathsf{Input}_p\times\mathsf{Seed}_p\times\N_0\to\mathsf{State}_p$
and $\mathsf{fee}_p\colon\mathsf{Input}_p\times\mathsf{Seed}_p\times\N_0\to\hsbrackets{0,\infty}$
satisfy for all $x\in\mathsf{Input}_p$, $\omega\in\mathsf{Seed}_p$, $j\in\N_0$ that
\begin{equation}\llabel{step-recursion}
 \begin{gathered}
 \mathsf{path}_p\hsparen{x,\omega,0}=\mathsf{initial}_p\hsparen{x,\omega}\\
 \text{and}\qquad
 \hsparen{\mathsf{path}_p\hsparen{x,\omega,j+1},\mathsf{fee}_p\hsparen{x,\omega,j}}
 =\mathsf{step}_p\hsparen{\mathsf{path}_p\hsparen{x,\omega,j}},
 \end{gathered}
\end{equation}
let $\mathsf{length}_p\colon\mathsf{Input}_p\times\mathsf{Seed}_p\to\N_0\cup\hsset{\infty}$
satisfy for all $x\in\mathsf{Input}_p$, $\omega\in\mathsf{Seed}_p$ that
\begin{equation}\llabel{execution-length}
 \mathsf{length}_p\hsparen{x,\omega}
 =\inf\hsparen[\big]{\hsset{j\in\N_0\colon\mathsf{path}_p\hsparen{x,\omega,j}\in\mathsf{Halt}_p}\cup\hsset{\infty}},
\end{equation}
let $\mathsf{record}_p\colon\mathsf{Input}_p\times\mathsf{Seed}_p\to\mathsf{Trace}$
and $\mathsf{Result}_p\colon\mathsf{Input}_p\times\mathsf{Seed}_p\to\mathcal V_{\mathsf{OutDim}_p}\cup\hsset{\infty}$ be functions,
assume for all $n\in\N_0$, $x\in\mathsf{Input}_p$, $\omega\in\mathsf{Seed}_p$
with $\mathsf{length}_p\hsparen{x,\omega}=n$ that
\begin{equation}\llabel{finite-execution}
 \begin{gathered}
 \mathsf{record}_p\hsparen{x,\omega}
 =\mathop{\tupleconcat}\nolimits_{j=1}^{n}
 \hsparen{\mathsf{fee}_p\hsparen{x,\omega,j-1}}\\
 \text{and}\qquad
 \mathsf{Result}_p\hsparen{x,\omega}
 =\mathop{\tupleconcat}\nolimits_{j=1}^{\mathsf{OutDim}_p}
 \hsparen{\coord{\coord{\mathsf{path}_p\hsparen{x,\omega,n}}{2}}{\coord{\mathsf{Return}_p}{j}}},
 \end{gathered}
\end{equation}
and assume for all $x\in\mathsf{Input}_p$, $\omega\in\mathsf{Seed}_p$
with $\mathsf{length}_p\hsparen{x,\omega}=\infty$ that
\begin{equation}\llabel{infinite-execution}
 \mathsf{record}_p\hsparen{x,\omega}=\infty
 \qquad\text{and}\qquad
 \mathsf{Result}_p\hsparen{x,\omega}=\infty,
\end{equation}
assume for all $m,N\in\N$, $b\in\N_0$, $k\in\N_0\cap\hsbrackets{0,m}$, $p\in\mathsf{Procedure}$,
$\iota\in\hsparen{\coord{\mathsf{Model}_{p,m,N}}{1}}^{N}$,
$K\in\mathcal V_b$ with $\hsparen{\forall\,j\in\hsset{i\in\N\colon i\le b}\colon K_j\in\N\cap\hsbrackets{1,m}}$
and all $A\subseteq\mathcal V_k$ with
\begin{equation}\llabel{admissible-program}
 \forall\,x\in A,\ \omega\in\mathsf{Seed}_p\colon
 \#\registerrun\hsparen[\big]{\hsparen{\mathsf{Seed}_p,\mathsf{Data}_p,m,N,b,K,\iota},
 x\mathbin{\tupleconcat}\mathop{\tupleconcat}\nolimits_{j=1}^{m-k}\hsparen{0},\omega}=1
\end{equation}
that there exists $q\in\mathsf{Procedure}$ such that
$\hsparen{\mathsf{Seed}_q,\mathsf{Oracle}_q,\mathsf{Data}_q}
=\hsparen{\mathsf{Seed}_p,\mathsf{Oracle}_p,\mathsf{Data}_p}$,
$\hsparen{\mathsf{Reg}_q,\mathsf{Lines}_q,\mathsf{Dim}_q,\mathsf{OutDim}_q}=\hsparen{m,N,k,b}$, and
\begin{equation}\llabel{program-availability}
 \hsparen{\mathsf{Code}_q,\mathsf{Return}_q,\mathsf{Input}_q}=\hsparen{\iota,K,A},
\end{equation}
let
\begin{equation}\llabel{request-space}
 \mathsf{Request}
 =\hsset{-1}\times\bigcup_{p\in\mathsf{Procedure}}
 \hsparen{\hsset{p}\times\mathsf{Input}_p\times\mathsf{Seed}_p},
\end{equation}
let
\begin{equation}\llabel{execution-graph}
 \mathsf{Execution}
 =\bigcup_{p\in\mathsf{Procedure}}
 \hsset[\big]{\hsparen{\hsparen{-1,\hsparen{p,x,\omega}},\mathsf{record}_p\hsparen{x,\omega}}\colon
 \hsparen{x,\omega}\in\mathsf{Input}_p\times\mathsf{Seed}_p},
\end{equation}
let
\begin{equation}\llabel{nontermination}
 \mathsf{Diverge}
 =\hsset[\big]{e\in\mathsf{Request}\colon
 \hsparen{e,\infty}\in\mathsf{Execution}},
\end{equation}
let $\mathsf{Expression}=\hsset{-2}\times\mathsf{Request}$,
let $\operatorname{Work}\colon\mathsf{Expression}\cup\mathsf{Request}\cup\mathsf{Trace}\to\hsbrackets{0,\infty}$
satisfy for all $n\in\N$,
$a=\hsparen{a_1,\ldots,a_n}\in\hsbrackets{0,\infty}^n$,
$s,t\in\mathsf{Trace}$, $q\in\hsbrackets{0,\infty}$ that
\begin{equation}\llabel{work-trace}
 \operatorname{Work}\hsparen{a}=\sum_{j=1}^n a_j,
 \qquad
 \operatorname{Work}\hsparen{\varnothing}=0,
 \qquad
 \operatorname{Work}\hsparen{\infty}=\infty,
\end{equation}
\begin{equation}\llabel{work-sequence}
 \operatorname{Work}\hsparen{s\diamond t}
 =\operatorname{Work}\hsparen{s}+\operatorname{Work}\hsparen{t},
\end{equation}
and
\begin{equation}\llabel{work-operation}
 \operatorname{Work}\hsparen{s\diamond t\diamond\hsparen{q}}
 =\operatorname{Work}\hsparen{s}+\operatorname{Work}\hsparen{t}+q,
\end{equation}
assume for all $p\in\mathsf{Procedure}$, $x\in\mathsf{Input}_p$, $\omega\in\mathsf{Seed}_p$ that
\begin{equation}\llabel{evaluation-work}
 \operatorname{Work}\hsparen{\hsparen{-1,\hsparen{p,x,\omega}}}
 =\operatorname{Work}\hsparen{\mathsf{record}_p\hsparen{x,\omega}},
\end{equation}
let $\mathsf{argument}\colon\mathsf{Expression}\to\mathsf{Request}$
satisfy for all $e\in\mathsf{Request}$ that
\begin{equation}\llabel{expression-request}
 \mathsf{argument}\hsparen{-2,e}=e,
\end{equation}
and assume for all $E\in\mathsf{Expression}$ that
\begin{equation}\llabel{expression-work}
 \operatorname{Work}\hsparen{E}
 =\operatorname{Work}\hsparen{\mathsf{argument}\hsparen{E}}\ifnocf.
\end{equation}
\cfload[.]
\end{athm}

\begin{athm}{setting}{set:analytic:seeds}
Assume \cref{set:cost:work}, let $\Theta=\bigcup_{k=1}^{\infty}\hsparen{\N_0}^k$,
let $\hsparen{\Omega,\mathcal S,\Prob}$ be a probability space,
for every $\ell\in\N$, $\theta=\hsparen{\theta_1,\ldots,\theta_\ell}\in\hsparen{\N_0}^\ell$
let $\mathfrak T_\theta\subseteq\Theta$ satisfy
\begin{equation}\llabel{extensions}
\mathfrak T_\theta=\bigcup_{m=\ell}^{\infty}
 \hsset[\big]{\vartheta=\hsparen{\vartheta_1,\ldots,\vartheta_m}\in\hsparen{\N_0}^m
 \colon\hsparen{\forall\,r\in\N\cap\hsbrackets{1,\ell}\colon\vartheta_r=\theta_r}},
\end{equation}
for every $\theta\in\Theta$, $k\in\N$ let
$\xi_{k,0}^{\theta}\colon\Omega\to\R$ be a standard normal \RV\
and let $\xi_{k,1}^{\theta}\colon\Omega\to\hsparen{0,1}$ be a uniformly distributed
\RV, and assume that $\xi_{k,b}^{\theta}$, $\hsparen{\theta,k,b}\in\Theta\times\N\times\hsset{0,1}$, are independent \cfload.
\end{athm}

\subsection{Single-term telescopes}

\begin{athm}{lemma}{lem:sample:mean}
Let $\hsparen{\Omega,\mathcal S,\Prob}$ be a probability space, let $p\in\hsopenclosed{1,2}$, $m\in\N$,
let $\hsparen{\mathcal E,\hsinner{\cdot,\cdot}_{\mathcal E},\hsnorm{\cdot}_{\mathcal E}}$ be a separable $\R$-Hilbert space,
let $\mathcal Z_i\colon\Omega\to\mathcal E$, $i\in\hsset{1,2,\ldots,m}$,
be \iid\ \RVs, and assume $\LpNorm{\mathcal Z_1}_{L^{p}\hsparen{\Prob;\mathcal E}}<\infty$ \cfload.
Then
\begin{equation}
\LpNorm{\E\hsbrackets{\mathcal Z_1}-m^{-1}\textstyle\sum_{i=1}^m\mathcal Z_i}_{L^{p}\hsparen{\Prob;\mathcal E}}
 \le2\LpNorm{\mathcal Z_1}_{L^{p}\hsparen{\Prob;\mathcal E}}m^{-\hsparen{p-1}/p}\llabel{eq:sample:mean}\ifnocf.
\end{equation}
\cfout[.]
\end{athm}
\begin{aproof}
\csname @cref@compressfalse\endcsname
Throughout this proof let $\nu\colon\mathcal P\hsparen{\hsset{-1,1}^m}\to\hsbrackets{0,1}$
satisfy for all $A\subseteq\hsset{-1,1}^m$ that
\begin{equation}\llabel{sign-measure}
 \nu\hsparen{A}=2^{-m}\sum_{z\in\hsset{-1,1}^m}\mathbf1_A\hsparen{z},
\end{equation}
let $\mathbf{\Omega}=\Omega^{m+1}\times\hsset{-1,1}^m$,
let $\mathbf{S}=\mathcal S^{\otimes\hsparen{m+1}}\otimes\mathcal P\hsparen{\hsset{-1,1}^m}$,
let $\mathbf{Q}=\Prob^{\otimes\hsparen{m+1}}\otimes\nu$,
for every $i\in\hsset{0,1,\ldots,m}$ let
$A_i\colon\mathbf{\Omega}\to\Omega$ satisfy for all
$\omega=\hsparen{\omega_0,\omega_1,\ldots,\omega_m}\in\Omega^{m+1}$, $z\in\hsset{-1,1}^m$ that
\begin{equation}\llabel{A-definition}
 A_i\hsparen{\omega,z}=\omega_i,
\end{equation}
and let $T=\hsparen{T_1,T_2,\ldots,T_m}\colon\mathbf{\Omega}\to\hsset{-1,1}^m$
satisfy for all $\omega\in\Omega^{m+1}$, $z\in\hsset{-1,1}^m$ that
\begin{equation}\llabel{T-definition}
 T\hsparen{\omega,z}=z\ifnocf.
\end{equation}
\cfload[.]
\startnewargseq
\argument{\lref{sign-measure};
 the fact that $\mathbf{Q}=\Prob^{\otimes\hsparen{m+1}}\otimes\nu$;
 the assumption that $\hsparen{\Omega,\mathcal S,\Prob}$ is a probability space;
}{that $\hsparen{\hsset{-1,1}^m,\mathcal P\hsparen{\hsset{-1,1}^m},\nu}$
and $\hsparen{\mathbf{\Omega},\mathbf{S},\mathbf{Q}}$ are probability spaces\dott}
\argument{
 \lref{A-definition};
 the fact that $\mathbf{Q}=\Prob^{\otimes\hsparen{m+1}}\otimes\nu$;
 the assumption that $\mathcal Z_i$, $i\in\hsset{1,2,\ldots,m}$, are \iid;
 the assumption that $\LpNorm{\mathcal Z_1}_{L^p\hsparen{\Prob;\mathcal E}}<\infty$;
 Jensen's inequality;
}{that
\begin{equation}\llabel{symmetrization}
 \begin{aligned}
 \E\hsbrackets{\hsnorm{\textstyle\sum_{i=1}^m\hsparen{\mathcal Z_i-\E\hsbrackets{\mathcal Z_1}}}_{\mathcal E}^p}\le\E_{\mathbf Q}\hsbrackets{\hsnorm{\textstyle\sum_{i=1}^m\hsparen{\mathcal Z_i\circ A_0-\mathcal Z_1\circ A_i}}_{\mathcal E}^p}\dott
 \end{aligned}
\end{equation}}
\argument{
 \lref{sign-measure}; \lref{A-definition}; \lref{T-definition}; \lref{symmetrization};
 the fact that $\mathbf{Q}=\Prob^{\otimes\hsparen{m+1}}\otimes\nu$;
 the assumption that $\mathcal Z_i$, $i\in\hsset{1,2,\ldots,m}$, are \iid;
 Fubini's theorem;
}{that
\begin{equation}\llabel{randomized-sum}
 \begin{aligned}
 \E_{\mathbf Q}\hsbrackets{\hsnorm{\textstyle\sum_{i=1}^m\hsparen{\mathcal Z_i\circ A_0-\mathcal Z_1\circ A_i}}_{\mathcal E}^p}=\E_{\mathbf Q}\hsbrackets{\hsnorm{\textstyle\sum_{i=1}^mT_i\hsparen{\mathcal Z_i\circ A_0-\mathcal Z_1\circ A_i}}_{\mathcal E}^p}\dott
 \end{aligned}
\end{equation}}
\argument{\lref{sign-measure}; \lref{A-definition}; \lref{T-definition};
 the fact that $\mathbf{Q}=\Prob^{\otimes\hsparen{m+1}}\otimes\nu$; Fubini's theorem;
}{that for all $i,j\in\hsset{1,2,\ldots,m}$ it holds that
\begin{equation}\llabel{conditional-orthogonality}
 \E_{\mathbf Q}\hsbrackets{T_iT_j\mid \hsparen{A_0,A_1,\ldots,A_m}}
 =\mathbf1_{\hsset{j}}\hsparen{i}\dott
\end{equation}}
\argument{
 \lref{symmetrization}; \lref{randomized-sum}; \lref{conditional-orthogonality};
 the fact that for all $a,b\in\hsclosedopen{0,\infty}$ it holds that $\hsparen{a+b}^{p/2}\le a^{p/2}+b^{p/2}$;
 Jensen's inequality; the triangle inequality;
}{that
\begin{equation}\llabel{eq:moment-chain}
 \begin{aligned}
 \E\hsbrackets{\hsnorm{\textstyle\sum_{i=1}^m\hsparen{\mathcal Z_i-\E\hsbrackets{\mathcal Z_1}}}_{\mathcal E}^p}&\le\E_{\mathbf Q}\hsbrackets{\hsparen{\textstyle\sum_{i=1}^m\hsnorm{\mathcal Z_i\circ A_0-\mathcal Z_1\circ A_i}_{\mathcal E}^2}^{p/2}}\\
 &\le\sum_{i=1}^m\E_{\mathbf Q}\hsbrackets{\hsnorm{\mathcal Z_i\circ A_0-\mathcal Z_1\circ A_i}_{\mathcal E}^p}\le2^pm\E\hsbrackets{\hsnorm{\mathcal Z_1}_{\mathcal E}^p}\dott
 \end{aligned}
\end{equation}}
\argument{
 \lref{eq:moment-chain};
}{\lref{eq:sample:mean}\dott}
\end{aproof}

\begin{athm}{setting}{set:sample:levels}
Assume \cref{set:cost:work}, let $\hsparen{\Omega,\mathcal S,\Prob}$ be a probability space, let $d,\mathfrak d\in\N$, $q\in\hsparen{0,1}$,
and for every $i\in\N$ let $\mathcal J_i\colon\Omega\to\N_0$ be a \RV\ with
$\forall\,\ell\in\N_0\colon\Prob\hsparen{\mathcal J_i=\ell}=\hsparen{1-q}q^\ell$ \cfload.
\end{athm}

\begin{athm}{setting}{set:sample:single-term}
Assume \cref{set:sample:levels}, let $\mathcal R\in\N$,
let $X\colon\Omega\to\R^d$ be a \RV,
let $\mathcal H\colon\R^d\times\Omega\to\R^{\mathfrak d}$ be measurable,
for every $i\in\hsset{1,2,\ldots,\mathcal R}$, $\ell\in\N_0$, $b\in\hsset{0,1}$ let
$\mathcal G_{\ell,b,i}\subseteq\mathcal S$ be a sigma-algebra,
let $\mathcal Z_{\ell,k,b,i}\colon\Omega\to\R^d$, $k\in\hsset{1,2,\ldots,2^\ell}$, be \iid\ \RVs\ with
$\hsparen{\mathcal Z_{\ell,1,b,i}}_*\hsparen{\Prob}=X_*\hsparen{\Prob}$,
for every $k\in\hsset{1,2,\ldots,2^\ell}$ let
$\mathsf H_{\ell,k,b,i}\colon\R^d\times\Omega\to\R^{\mathfrak d}$ be
$\hsparen{\mathcal B\hsparen{\R^d}\otimes\mathcal G_{\ell,b,i}}/\mathcal B\hsparen{\R^{\mathfrak d}}$-measurable,
assume for all $w\in\R^d$ that
$\mathsf H_{\ell,k,b,i}\hsparen{w,\cdot}$, $k\in\hsset{1,2,\ldots,2^\ell}$, are \iid,
assume for all $w\in\R^d$ that
\begin{equation}\llabel{observer-law}
 \hsparen[\big]{\mathsf H_{\ell,1,b,i}\hsparen{w,\cdot}}_*\hsparen{\Prob}
 =\hsparen[\big]{\mathcal H\hsparen{w,\cdot}}_*\hsparen{\Prob},
\end{equation}
and assume that
$\sigma\hsparen{\mathcal Z_{\ell,k,b,i}\colon k\in\hsset{1,2,\ldots,2^\ell}}$ and $\mathcal G_{\ell,b,i}$ are independent,
for every $i\in\hsset{1,2,\ldots,\mathcal R}$ let $\mathcal A_i\subseteq\mathcal S$ satisfy
\begin{equation}\llabel{data-sigma-algebra}
 \mathcal A_i=\sigma\hsparen[\bigg]{
 \sigma\hsparen{\mathcal Z_{\ell,k,b,i}\colon\ell\in\N_0,\,b\in\hsset{0,1},\,k\in\hsset{1,2,\ldots,2^\ell}}
 \cup\bigcup_{\ell=0}^\infty\bigcup_{b=0}^1\mathcal G_{\ell,b,i}},
\end{equation}
assume that
$\mathcal A_1,\mathcal A_2,\ldots,\mathcal A_{\mathcal R},\allowbreak\sigma\hsparen{\mathcal J_1},\sigma\hsparen{\mathcal J_2},\ldots,\sigma\hsparen{\mathcal J_{\mathcal R}}$ are independent,
for every $i\in\hsset{1,2,\ldots,\mathcal R}$, $\ell\in\N_0$, $b\in\hsset{0,1}$ let
$Z_{\ell,b,i}\colon\Omega\to\R^d$ satisfy
\begin{equation}\llabel{empirical-mean}
 Z_{\ell,b,i}=2^{-\ell}\sum_{k=1}^{2^\ell}\mathcal Z_{\ell,k,b,i},
\end{equation}
for every $i\in\hsset{1,2,\ldots,\mathcal R}$, $\ell\in\N_0$ let
$P_{\ell,i}\colon\Omega\to\R^{\mathfrak d}$ and $Q_{\ell,i}\colon\Omega\to\R^{\mathfrak d}$ satisfy
\begin{equation}\llabel{level-values}
 P_{\ell,i}=2^{-\ell}\sum_{k=1}^{2^\ell}\mathsf H_{\ell,k,0,i}\hsparen{Z_{\ell,0,i}}
 \qquad\text{and}\qquad
 Q_{\ell,i}=2^{-\ell}\sum_{k=1}^{2^\ell}\mathsf H_{\ell,k,1,i}\hsparen{Z_{\ell,1,i}},
\end{equation}
assume for all $i\in\hsset{1,2,\ldots,\mathcal R}$, $\ell\in\N$ that $Q_{\ell-1,i}$ and $P_{\ell,i}$ are independent,
for every $i\in\hsset{1,2,\ldots,\mathcal R}$, $\ell\in\N_0$ let
$\Delta_{\ell,i}\colon\Omega\to\R^{\mathfrak d}$ satisfy
\begin{equation}\llabel{increment-definition}
 \Delta_{\ell,i}=\begin{cases}
 P_{0,i}&\colon\ell=0\\
 P_{\ell,i}-Q_{\ell-1,i}&\colon\ell>0,
 \end{cases}
\end{equation}
and let $Y\colon\Omega\to\R^{\mathfrak d}$ and $\mathcal M\colon\Omega\to\N_0\cup\hsset{\infty}$ satisfy
\begin{equation}\llabel{average-output}
 Y=\mathcal R^{-1}\sum_{i=1}^{\mathcal R}
 \frac{\Delta_{\mathcal J_i,i}}{\hsparen{1-q}q^{\mathcal J_i}}
 \qquad\text{and}\qquad
 \mathcal M=\sum_{i=1}^{\mathcal R}
 \hsparen{2^{\mathcal J_i}+\mathbf1_{\N}\hsparen{\mathcal J_i}2^{\mathcal J_i-1}}\ifnocf.
\end{equation}
\cfload[.]
\end{athm}

\begin{athm}{lemma}{lem:sample:exact}
Assume \cref{set:sample:single-term},
let $\theta\in\hsparen{0,1}$, $n\in\N$, $j\in\hsset{1,2,\ldots,n}$,
$A,\mathfrak A,K,M\in\hsclosedopen{0,\infty}$,
assume $q\in\mathbb Q\cap\hsbrackets{2^{-1}-\hsparen{16n}^{-1}\theta,2^{-1}-\hsparen{32n}^{-1}\theta}$,
for every $k\in\hsset{0,1,\ldots,n}$ let $\mathfrak p_k=2-n^{-1}\theta k$,
assume $\LpNorm{X}_{L^{\mathfrak p_{j-1}}\hsparen{\Prob;\R^d}}\le M$,
let $\mathbf{H}\in C\hsparen{\R^d,\R^{\mathfrak d}}$ satisfy
\begin{equation}\llabel{eq:sample:coefficient-assumptions}
 \sup_{w\in\R^d}\hsabs{\mathbf{H}\hsparen{w}}\le A
 \qquad\text{and}\qquad
 \lipconstant\hsparen{\mathbf{H}}\le K,
\end{equation}
assume for all $w\in\R^d$ that
\begin{equation}\llabel{eq:sample:noisy-oracle}
 \E\hsbrackets{\mathcal H\hsparen{w,\cdot}}=\mathbf{H}\hsparen{w}
 \qquad\text{and}\qquad
 \LpNorm{\mathcal H\hsparen{w,\cdot}}_{L^{2}\hsparen{\Prob;\R^{\mathfrak d}}}\le\mathfrak A,
\end{equation}
let $B=6\hsparen{KM+\max\hsset{1,A,\mathfrak A}}\hsparen{1-q}^{\hsparen{1-\mathfrak p_j}/\mathfrak p_j}\hsparen{1-2^{\mathfrak p_j/\mathfrak p_{j-1}-\mathfrak p_j}q^{1-\mathfrak p_j}}^{-1/\mathfrak p_j}$,
and assume
\begin{equation}\llabel{eq:sample:normalization}
 \mathcal R=\hsceil[\bigg]{\hsparen[\bigg]{\frac{2B}{\max\hsset{1,A,\mathfrak A}}}^{\mathfrak p_j/\hsparen{\mathfrak p_j-1}}}\ifnocf.
\end{equation}
\cfload[.]
Then
\begin{enumerate}[label=(\roman*)]
\item\llabel{output} it holds that $\E\hsbrackets{Y}=\mathbf{H}\hsparen{\E\hsbrackets{X}}$,
\item\llabel{moment} it holds that $\LpNorm{Y}_{L^{\mathfrak p_j}\hsparen{\Prob;\R^{\mathfrak d}}}\le2\max\hsset{1,A,\mathfrak A}$,
\item\llabel{gap} it holds that $\mathfrak p_j\hsparen{1-\hsparen{\mathfrak p_{j-1}}^{-1}}+\hsparen{\ln2}^{-1}\hsparen{\mathfrak p_j-1}\ln\hsparen{q}\ge\hsparen{4n}^{-1}\theta>0$,
\item\llabel{calls} it holds that $\E\hsbrackets{\mathcal M}\le\hsparen{10^6\theta^{-1}}^{4/\hsparen{1-\theta}}n^{\mathfrak p_n/\hsparen{\mathfrak p_n-1}}\hsparen{1+\hsparen{\max\hsset{1,A,\mathfrak A}}^{-1}KM}^{\mathfrak p_n/\hsparen{\mathfrak p_n-1}}$, and
\item\llabel{independence} it holds for all
$E\in\sigma\hsparen{\mathcal Z_{\ell,k,b,i}\colon i\in\hsset{1,2,\ldots,\mathcal R},\,\ell\in\N_0,\,b\in\hsset{0,1},\,k\in\hsset{1,2,\ldots,2^\ell}}$,
$F\in\sigma\hsparen{\mathcal J_1,\mathcal J_2,\ldots,\mathcal J_{\mathcal R}}$ that
$\Prob\hsparen{E\cap F}=\Prob\hsparen{E}\Prob\hsparen{F}$.
\end{enumerate}
\cfout
\end{athm}
\begin{aproof}
\csname @cref@compressfalse\endcsname
\startnewargseq
\argument{
 the assumption that for all $k\in\hsset{0,1,\ldots,n}$ it holds that $\mathfrak p_k=2-n^{-1}\theta k$;
 the assumption that $q\in\hsbrackets{2^{-1}-\hsparen{16n}^{-1}\theta,2^{-1}-\hsparen{32n}^{-1}\theta}$;
 the fact that for all $v\in\hsclosedopen{0,1}$ it holds that $-\ln\hsparen{1-v}\le v/\hsparen{1-v}$;
}{that
\begin{equation}\llabel{exponent-range}
 1<\mathfrak p_j<\mathfrak p_{j-1}\le2,
 \qquad
 0<1-\frac{1}{\mathfrak p_{j-1}}\le\frac{1}{2},
\end{equation}
\begin{equation}\llabel{geometric-exponent}
 0<-\frac{\ln\hsparen{2q}}{\ln2}
 \le\frac{1-2q}{2q\ln2}
 \le\frac{\theta}{\hsparen{8n-\theta}\ln2}
 \le\frac{\theta}{4n},
\end{equation}
and
\begin{equation}\llabel{eq:exponent-gap}
 \mathfrak p_j\hsparen[\Big]{1-\frac{1}{\mathfrak p_{j-1}}}+\frac{\hsparen{\mathfrak p_j-1}\ln\hsparen{q}}{\ln2}
 =\frac{\mathfrak p_{j-1}-\mathfrak p_j}{\mathfrak p_{j-1}}+\frac{\hsparen{\mathfrak p_j-1}\ln\hsparen{2q}}{\ln2}
 \ge\frac{\theta}{4n}>0\dott
\end{equation}}
\argument{\lref{eq:exponent-gap};
}{\lref{gap}\dott}
\startnewargseq
\argument{\cref{set:sample:single-term.observer-law}; \cref{set:sample:single-term.empirical-mean}; \cref{set:sample:single-term.level-values}; \lref{eq:sample:noisy-oracle};
 the assumption that for all $i\in\hsset{1,2,\ldots,\mathcal R}$, $\ell\in\N_0$, $k\in\hsset{1,2,\ldots,2^\ell}$ it holds that
 $\mathsf H_{\ell,k,0,i}$ is $\hsparen{\mathcal B\hsparen{\R^d}\otimes\mathcal G_{\ell,0,i}}/\mathcal B\hsparen{\R^{\mathfrak d}}$-measurable;
 the assumption that for all $i\in\hsset{1,2,\ldots,\mathcal R}$, $\ell\in\N_0$, $w\in\R^d$ it holds that
 $\mathsf H_{\ell,k,0,i}\hsparen{w}$, $k\in\hsset{1,2,\ldots,2^\ell}$, are \iid;
 the assumption that for all $i\in\hsset{1,2,\ldots,\mathcal R}$, $\ell\in\N_0$ it holds that
 $\sigma\hsparen{\mathcal Z_{\ell,k,0,i}\colon k\in\hsset{1,2,\ldots,2^\ell}}$ and $\mathcal G_{\ell,0,i}$ are independent;
 Fubini's theorem;
}{that for all $i\in\hsset{1,2,\ldots,\mathcal R}$, $\ell\in\N_0$ it holds that
\begin{equation}\llabel{eq:observer-error-sq}
 \begin{aligned}
 \E\hsbrackets{\hsabs{P_{\ell,i}-\mathbf{H}\circ Z_{\ell,0,i}}^2}=2^{-2\ell}\sum_{k=1}^{2^\ell}\int_{\R^d}
 \E\hsbrackets{\hsabs{\mathsf H_{\ell,k,0,i}\hsparen{w}-\mathbf{H}\hsparen{w}}^2}
 \hsparen{Z_{\ell,0,i}}_*\hsparen{\Prob}\hsparen{\dd w}
 \le\mathfrak A^2 2^{-\ell}\dott
 \end{aligned}
\end{equation}}
\argument{\cref{set:sample:single-term.empirical-mean}; \cref{set:sample:single-term.level-values}; \lref{eq:sample:coefficient-assumptions}; \lref{exponent-range}; \lref{eq:observer-error-sq};
 the assumption that $\LpNorm{X}_{L^{\mathfrak p_{j-1}}\hsparen{\Prob;\R^d}}\le M$;
 the assumption that for all $i\in\hsset{1,2,\ldots,\mathcal R}$, $\ell\in\N_0$ it holds that
 $\mathcal Z_{\ell,k,0,i}$, $k\in\hsset{1,2,\ldots,2^\ell}$, are \iid\ and that
 $\hsparen{\mathcal Z_{\ell,1,0,i}}_*\hsparen{\Prob}=X_*\hsparen{\Prob}$;
 \cref{lem:sample:mean} (applied for every $i\in\hsset{1,2,\ldots,\mathcal R}$, $\ell\in\N_0$ with $p\curvearrowleft \mathfrak p_{j-1}$, $m\curvearrowleft 2^\ell$, $\mathcal E\curvearrowleft \R^d$,
 $\hsparen{\mathcal Z_k}_{k\in\hsset{1,2,\ldots,m}}\curvearrowleft \hsparen{\mathcal Z_{\ell,k,0,i}}_{k\in\hsset{1,2,\ldots,2^\ell}}$
 in the notation of \cref{lem:sample:mean}); Jensen's inequality; the triangle inequality;
}{that for all $i\in\hsset{1,2,\ldots,\mathcal R}$, $\ell\in\N_0$ it holds that
\begin{equation}\llabel{eq:sample:level-error}
 \begin{aligned}
 \LpNorm{P_{\ell,i}-\mathbf{H}\hsparen{\E\hsbrackets{X}}}_{L^{\mathfrak p_{j-1}}\hsparen{\Prob;\R^{\mathfrak d}}}
 &\le\LpNorm{P_{\ell,i}-\mathbf{H}\circ Z_{\ell,0,i}}_{L^{\mathfrak p_{j-1}}\hsparen{\Prob;\R^{\mathfrak d}}}
 +K\LpNorm{Z_{\ell,0,i}-\E\hsbrackets{X}}_{L^{\mathfrak p_{j-1}}\hsparen{\Prob;\R^d}}\\
 &\le\mathfrak A2^{-\ell/2}+2KM2^{\ell/\mathfrak p_{j-1}-\ell}
 \le\hsparen{2KM+\max\hsset{1,A,\mathfrak A}}2^{\ell/\mathfrak p_{j-1}-\ell}\dott
 \end{aligned}
\end{equation}}
\argument{\cref{set:sample:single-term.observer-law}; \cref{set:sample:single-term.empirical-mean}; \cref{set:sample:single-term.level-values}; \cref{set:sample:single-term.increment-definition};
 the assumption that for all $i\in\hsset{1,2,\ldots,\mathcal R}$, $\ell\in\N_0$, $b\in\hsset{0,1}$ it holds that
 $\mathcal Z_{\ell,k,b,i}$, $k\in\hsset{1,2,\ldots,2^\ell}$, are \iid\ and that
 $\hsparen{\mathcal Z_{\ell,1,b,i}}_*\hsparen{\Prob}=X_*\hsparen{\Prob}$;
 the fact that for all $i\in\hsset{1,2,\ldots,\mathcal R}$, $\ell\in\N_0$, $b\in\hsset{0,1}$, $k\in\hsset{1,2,\ldots,2^\ell}$ it holds that
 $\mathsf H_{\ell,k,b,i}$ is $\hsparen{\mathcal B\hsparen{\R^d}\otimes\mathcal G_{\ell,b,i}}/\mathcal B\hsparen{\R^{\mathfrak d}}$-measurable;
 the assumption that for all $i\in\hsset{1,2,\ldots,\mathcal R}$, $\ell\in\N_0$, $b\in\hsset{0,1}$, $w\in\R^d$ it holds that
 $\mathsf H_{\ell,k,b,i}\hsparen{w}$, $k\in\hsset{1,2,\ldots,2^\ell}$, are \iid;
 the assumption that for all $i\in\hsset{1,2,\ldots,\mathcal R}$, $\ell\in\N_0$, $b\in\hsset{0,1}$ it holds that
 $\sigma\hsparen{\mathcal Z_{\ell,k,b,i}\colon k\in\hsset{1,2,\ldots,2^\ell}}$ and $\mathcal G_{\ell,b,i}$ are independent;
 the assumption that for all $i\in\hsset{1,2,\ldots,\mathcal R}$, $\ell\in\N$ it holds that $Q_{\ell-1,i}$ and $P_{\ell,i}$ are independent;
 Fubini's theorem;
}{that for all $i\in\hsset{1,2,\ldots,\mathcal R}$, $\ell\in\N_0$ it holds that
\begin{equation}\llabel{coarse-law}
 \hsparen{Q_{\ell,i}}_*\hsparen{\Prob}=\hsparen{P_{\ell,i}}_*\hsparen{\Prob}
 \qquad\text{and}\qquad
 \hsparen{\Delta_{\ell,i}}_*\hsparen{\Prob}=\hsparen{\Delta_{\ell,1}}_*\hsparen{\Prob}\dott
\end{equation}}
\argument{\cref{set:sample:single-term.increment-definition}; \lref{eq:sample:noisy-oracle}; \lref{eq:sample:level-error}; \lref{coarse-law};
 the fact that $1+2^{1-1/\mathfrak p_{j-1}}<3$; the triangle inequality;
}{that for all $i\in\hsset{1,2,\ldots,\mathcal R}$, $\ell\in\N_0$ it holds that
\begin{equation}\llabel{increments}
 \LpNorm{\Delta_{\ell,i}}_{L^{\mathfrak p_{j-1}}\hsparen{\Prob;\R^{\mathfrak d}}}
 \le6\hsparen{KM+\max\hsset{1,A,\mathfrak A}}2^{\ell/\mathfrak p_{j-1}-\ell}\dott
\end{equation}}
\argument{the assumption that for all $i\in\hsset{1,2,\ldots,\mathcal R}$, $\ell\in\N_0$ it holds that
 $\Prob\hsparen{\mathcal J_i=\ell}=\hsparen{1-q}q^\ell$; \cref{set:sample:single-term.data-sigma-algebra}; \cref{set:sample:single-term.average-output}; \lref{coarse-law};
 the assumption that $\mathcal A_1,\mathcal A_2,\ldots,\mathcal A_{\mathcal R},\allowbreak\sigma\hsparen{\mathcal J_1},\sigma\hsparen{\mathcal J_2},\ldots,\sigma\hsparen{\mathcal J_{\mathcal R}}$ are independent;
 the fact that for all $i\in\hsset{1,2,\ldots,\mathcal R}$, $\ell\in\N_0$ it holds that $\Delta_{\ell,i}$ is $\mathcal A_i$-measurable;
the monotone class theorem;
}{that for all $F_1,F_2,\ldots,F_{\mathcal R}\in\mathcal B\hsparen{\R^{\mathfrak d}}$ it holds that
\begin{equation}\llabel{iid-outputs}
 \Prob\hsparen[\Bigg]{\bigcap_{i=1}^{\mathcal R}
 \hsset[\bigg]{\frac{\Delta_{\mathcal J_i,i}}{\hsparen{1-q}q^{\mathcal J_i}}\in F_i}}
 =\prod_{i=1}^{\mathcal R}\Prob\hsparen[\bigg]{\frac{\Delta_{\mathcal J_1,1}}{\hsparen{1-q}q^{\mathcal J_1}}\in F_i}\dott
\end{equation}}
\argument{the assumption that for all $i\in\hsset{1,2,\ldots,\mathcal R}$, $\ell\in\N_0$ it holds that
 $\Prob\hsparen{\mathcal J_i=\ell}=\hsparen{1-q}q^\ell$; \cref{set:sample:single-term.data-sigma-algebra}; \cref{set:sample:single-term.average-output}; \lref{gap}; \lref{increments};
 the assumption that $B=6\hsparen{KM+\max\hsset{1,A,\mathfrak A}}\hsparen{1-q}^{\hsparen{1-\mathfrak p_j}/\mathfrak p_j}\hsparen{1-2^{\mathfrak p_j/\mathfrak p_{j-1}-\mathfrak p_j}q^{1-\mathfrak p_j}}^{-1/\mathfrak p_j}$;
 the assumption that for all $i\in\hsset{1,2,\ldots,\mathcal R}$ it holds that $\mathcal A_i$ and $\sigma\hsparen{\mathcal J_i}$ are independent;
 Jensen's inequality; 
}{that for all $i\in\hsset{1,2,\ldots,\mathcal R}$ it holds that
\begin{equation}\llabel{eq:sample:single-moment}
 \begin{aligned}
 \E\hsbrackets[\bigg]{\hsabs[\bigg]{\frac{\Delta_{\mathcal J_i,i}}{\hsparen{1-q}q^{\mathcal J_i}}}^{\mathfrak p_j}}
 &=\sum_{\ell=0}^\infty\hsbrackets{\hsparen{1-q}q^\ell}^{1-\mathfrak p_j}
 \E\hsbrackets{\hsabs{\Delta_{\ell,i}}^{\mathfrak p_j}}\\
 &\le \hsbrackets{6\hsparen{KM+\max\hsset{1,A,\mathfrak A}}}^{\mathfrak p_j}\hsparen{1-q}^{1-\mathfrak p_j}
 \sum_{\ell=0}^\infty\hsparen{2^{\mathfrak p_j/\mathfrak p_{j-1}-\mathfrak p_j}q^{1-\mathfrak p_j}}^\ell
 =B^{\mathfrak p_j}\dott
 \end{aligned}
\end{equation}}
\argument{the assumption that for all $i\in\hsset{1,2,\ldots,\mathcal R}$, $\ell\in\N_0$ it holds that
 $\Prob\hsparen{\mathcal J_i=\ell}=\hsparen{1-q}q^\ell$; \cref{set:sample:single-term.data-sigma-algebra}; \cref{set:sample:single-term.average-output}; \lref{eq:sample:level-error}; \lref{coarse-law}; \lref{eq:sample:single-moment};
 the assumption that for all $i\in\hsset{1,2,\ldots,\mathcal R}$ it holds that $\mathcal A_i$ and $\sigma\hsparen{\mathcal J_i}$ are independent;
}{that for all $i\in\hsset{1,2,\ldots,\mathcal R}$ it holds that
\begin{equation}\llabel{eq:sample:telescope}
 \begin{aligned}
 \E\hsbrackets[\bigg]{\frac{\Delta_{\mathcal J_i,i}}{\hsparen{1-q}q^{\mathcal J_i}}}
 =\E\hsbrackets{P_{0,i}}+\sum_{\ell=1}^\infty\E\hsbrackets{P_{\ell,i}-Q_{\ell-1,i}}=\lim_{m\to\infty}\E\hsbrackets{P_{m,i}}=\mathbf{H}\hsparen{\E\hsbrackets{X}}\dott
 \end{aligned}
\end{equation}}
\argument{\cref{set:sample:single-term.average-output}; \lref{eq:sample:normalization}; \lref{iid-outputs}; \lref{eq:sample:single-moment}; \lref{eq:sample:telescope};
 \cref{lem:sample:mean} (applied with $p\curvearrowleft \mathfrak p_j$, $m\curvearrowleft \mathcal R$, $\mathcal E\curvearrowleft \R^{\mathfrak d}$,
 $\hsparen{\mathcal Z_i}_{i\in\hsset{1,2,\ldots,m}}\curvearrowleft \hsparen{\hsbrackets{\hsparen{1-q}q^{\mathcal J_i}}^{-1}\Delta_{\mathcal J_i,i}}_{i\in\hsset{1,2,\ldots,\mathcal R}}$
 in the notation of \cref{lem:sample:mean});
}{that $\E\hsbrackets{Y}=\mathbf{H}\hsparen{\E\hsbrackets{X}}$ and 
\begin{equation}\llabel{eq:six-average}
 \LpNorm{Y-\mathbf{H}\hsparen{\E\hsbrackets{X}}}_{L^{\mathfrak p_j}\hsparen{\Prob;\R^{\mathfrak d}}}
 \le2B\mathcal R^{-\hsparen{\mathfrak p_j-1}/\mathfrak p_j}\le\max\hsset{1,A,\mathfrak A}\dott
\end{equation}}
\argument{\lref{eq:sample:coefficient-assumptions}; \lref{eq:six-average};
 the triangle inequality;
}{\lref{output,moment}\dott}
\startnewargseq
\argument{the assumption that for all $i\in\hsset{1,2,\ldots,\mathcal R}$, $\ell\in\N_0$ it holds that
 $\Prob\hsparen{\mathcal J_i=\ell}=\hsparen{1-q}q^\ell$;
 the assumption that $q\in\hsbrackets{2^{-1}-\hsparen{16n}^{-1}\theta,2^{-1}-\hsparen{32n}^{-1}\theta}$;
}{that for all $i\in\hsset{1,2,\ldots,\mathcal R}$ it holds that
\begin{equation}\llabel{eq:sample:geometric-work}
 \frac32\E\hsbrackets{2^{\mathcal J_i}}
 =\frac{3\hsparen{1-q}}{2\hsparen{1-2q}}
 \le\frac{24n}{\theta}\dott
\end{equation}}
\argument{\lref{eq:sample:normalization}; \lref{gap}; \lref{eq:sample:geometric-work};
 the assumption that $B=6\hsparen{KM+\max\hsset{1,A,\mathfrak A}}\hsparen{1-q}^{\hsparen{1-\mathfrak p_j}/\mathfrak p_j}\hsparen{1-2^{\mathfrak p_j/\mathfrak p_{j-1}-\mathfrak p_j}q^{1-\mathfrak p_j}}^{-1/\mathfrak p_j}$;
 the assumption that for all $k\in\hsset{0,1,\ldots,n}$ it holds that $\mathfrak p_k=2-n^{-1}\theta k$;
 the fact that for all $v\in\hsparen{0,\infty}$ it holds that $\hsparen{1-e^{-v}}^{-1}\le1+v^{-1}$;
}{that
\begin{equation}\llabel{eq:replications-last}
 \begin{aligned}
 \mathcal R&\le\hsparen{10^6\theta^{-1}}^{4/\hsparen{1-\theta}}n^{1/\hsparen{\mathfrak p_j-1}}\hsparen[\bigg]{1+\frac{KM}{\max\hsset{1,A,\mathfrak A}}}^{\mathfrak p_j/\hsparen{\mathfrak p_j-1}}\\
 &\le\hsparen{10^6\theta^{-1}}^{4/\hsparen{1-\theta}}n^{1/\hsparen{\mathfrak p_n-1}}\hsparen[\bigg]{1+\frac{KM}{\max\hsset{1,A,\mathfrak A}}}^{\mathfrak p_n/\hsparen{\mathfrak p_n-1}}
 \end{aligned}
\end{equation}
and
\begin{equation}\llabel{count-factor}
 \frac{3}{2}\mathcal R\E\hsbrackets{2^{\mathcal J_1}}
 \le\hsparen{10^6\theta^{-1}}^{4/\hsparen{1-\theta}}n^{\mathfrak p_n/\hsparen{\mathfrak p_n-1}}\hsparen[\bigg]{1+\frac{KM}{\max\hsset{1,A,\mathfrak A}}}^{\mathfrak p_n/\hsparen{\mathfrak p_n-1}}\dott
\end{equation}}
\argument{\cref{set:sample:single-term.data-sigma-algebra}; \cref{set:sample:single-term.average-output}; \lref{eq:sample:geometric-work}; \lref{count-factor};
 the assumption that $\mathcal A_1,\mathcal A_2,\ldots,\mathcal A_{\mathcal R},\sigma\hsparen{\mathcal J_1},\sigma\hsparen{\mathcal J_2},\ldots,\sigma\hsparen{\mathcal J_{\mathcal R}}$ are independent;
 the monotone class theorem;
}{\lref{calls,independence}\dott}
\end{aproof}

\begin{athm}{lemma}{lem:sample:modulus}
Assume \cref{set:sample:single-term},
let $\theta\in\hsparen{0,1}$, $n\in\N$, $j\in\hsset{1,2,\ldots,n}$,
$M,L\in\hsclosedopen{0,\infty}$, $\mathscr A\in\hsclosedopen{1,\infty}$,
assume $q\in\mathbb Q\cap\hsbrackets{2^{-1}-\hsparen{8n}^{-1}\theta,2^{-1}-\hsparen{32n}^{-1}\theta}$,
for every $k\in\hsset{0,1,\ldots,n}$ let $\mathfrak p_k=2-n^{-1}\theta k$,
assume $\LpNorm{X}_{L^{\mathfrak p_{j-1}}\hsparen{\Prob;\R^d}}\le M$,
let $\mathbf{H}\in C\hsparen{\R^d,\R^{\mathfrak d}}$ satisfy for all $v,w\in\R^d$ that
\begin{equation}\llabel{lipschitz}
 \hsabs{\mathbf{H}\hsparen{v}-\mathbf{H}\hsparen{w}}\le L\hsabs{v-w},
\end{equation}
assume for all $w\in\R^d$ that
\begin{equation}\llabel{data}
 \E\hsbrackets{\mathcal H\hsparen{w,\cdot}}=\mathbf{H}\hsparen{w}
 \qquad\text{and}\qquad
 \LpNorm{\mathcal H\hsparen{w,\cdot}}_{L^2\hsparen{\Prob;\R^{\mathfrak d}}}\le\mathscr A,
\end{equation}
and let $\mathfrak B\in\R$ satisfy
\begin{equation}\llabel{eq:sample:modulus-normalization}
 \mathfrak B=\hsparen{12L\max\hsset{1,M}+3\mathscr A}
 \hsparen[\bigg]{\frac{8e^2n}{\theta\ln2}}^{1/\mathfrak p_j}
 \qquad\text{and}\qquad
 \mathcal R=\hsceil[\bigg]{\hsparen[\bigg]{\frac{2\mathfrak B}{\mathscr A}}^{\mathfrak p_j/\hsparen{\mathfrak p_j-1}}}\ifnocf.
\end{equation}
\cfload[.]
Then
\begin{enumerate}[label=(\roman*)]
\item\llabel{output} it holds that
$\E\hsbrackets[\big]{\hsparen{\hsparen{1-q}q^{\mathcal J_1}}^{-1}\Delta_{\mathcal J_1,1}}
=\E\hsbrackets{Y}=\mathbf{H}\hsparen{\E\hsbrackets{X}}$,
\item\llabel{moment} it holds that
$\LpNorm[\big]{\frac{\Delta_{\mathcal J_1,1}}{\hsparen{1-q}q^{\mathcal J_1}}}_{L^{\mathfrak p_j}\hsparen{\Prob;\R^{\mathfrak d}}}
\le3\hsparen{2LM+\mathscr A}\hsparen{\frac{32n}{\theta}}^{1/\mathfrak p_j}$ and
$\LpNorm{Y}_{L^{\mathfrak p_j}\hsparen{\Prob;\R^{\mathfrak d}}}\le2\mathscr A$,
and
\item\llabel{independence} it holds for all
$E\in\sigma\hsparen{\mathcal Z_{\ell,k,b,i}\colon i\in\hsset{1,2,\ldots,\mathcal R},\,\ell\in\N_0,\,b\in\hsset{0,1},\,k\in\hsset{1,2,\ldots,2^\ell}}$,
$F\in\sigma\hsparen{\mathcal J_1,\mathcal J_2,\ldots,\mathcal J_{\mathcal R},\mathcal M}$ that
$\Prob\hsparen{E\cap F}=\Prob\hsparen{E}\Prob\hsparen{F}$.
\end{enumerate}
\cfout
\end{athm}
\begin{aproof}
\csname @cref@compressfalse\endcsname
\startnewargseq
\argument{
 the assumption that $\theta\in\hsparen{0,1}$, $n\in\N$, and $j\in\hsset{1,2,\ldots,n}$;
 the assumption that for all $k\in\hsset{0,1,\ldots,n}$ it holds that $\mathfrak p_k=2-n^{-1}\theta k$;
}{that
\begin{equation}\llabel{exponent-range}
 1<\mathfrak p_j=\mathfrak p_{j-1}-\frac{\theta}{n}<\mathfrak p_{j-1}\le2
 \qquad\text{and}\qquad
 0<1-\frac{1}{\mathfrak p_{j-1}}\le\frac{1}{2}\dott
\end{equation}}
\argument{\lref{exponent-range};
 the assumption that for all $k\in\hsset{0,1,\ldots,n}$ it holds that $\mathfrak p_k=2-n^{-1}\theta k$;
 the assumption that $q\in\hsbrackets{2^{-1}-\hsparen{8n}^{-1}\theta,2^{-1}-\hsparen{32n}^{-1}\theta}$;
 the fact that for all $v\in\hsclosedopen{0,1}$ it holds that $-\ln\hsparen{1-v}\le v/\hsparen{1-v}$;
}{that
\begin{equation}\llabel{geometric-exponent}
 \begin{aligned}
 -\frac{\ln\hsparen{2^{\mathfrak p_j/\mathfrak p_{j-1}-\mathfrak p_j}q^{1-\mathfrak p_j}}}{\ln2}
 &=\frac{\theta}{n\mathfrak p_{j-1}}
   +\frac{\hsparen{\mathfrak p_j-1}\ln\hsparen{2q}}{\ln2}\\
 &\ge\frac{\theta}{2n}
   -\frac{\hsparen{1-n^{-1}\theta}\theta}{\hsparen{4n-\theta}\ln2}
 \ge\frac{\theta}{2n}-\frac{\theta}{4n\ln2}
 \ge\frac{\theta}{8n}\dott
 \end{aligned}
\end{equation}}
\argument{\lref{exponent-range}; \lref{geometric-exponent};
 the fact that $0<q<2^{-1}$;
 the fact that for all $v\in\hsparen{0,\infty}$ it holds that $\hsparen{1-e^{-v}}^{-1}\le1+v^{-1}$;
}{that
\begin{equation}\llabel{geometric-factor}
 \frac{\hsparen{1-q}^{1-\mathfrak p_j}}{1-2^{\mathfrak p_j/\mathfrak p_{j-1}-\mathfrak p_j}q^{1-\mathfrak p_j}}
 \le\frac{2}{1-2^{-\theta/\hsparen{8n}}}
 \le2\hsparen[\bigg]{1+\frac{8n}{\theta\ln2}}
 \le\frac{32n}{\theta}\dott
\end{equation}}
\startnewargseq
\argument{\cref{set:sample:single-term.empirical-mean};
 the assumption that for all $i\in\hsset{1,2,\ldots,\mathcal R}$, $\ell\in\N_0$, $b\in\hsset{0,1}$ it holds that
 $\sigma\hsparen{\mathcal Z_{\ell,k,b,i}\colon k\in\hsset{1,2,\ldots,2^\ell}}$ and $\mathcal G_{\ell,b,i}$ are independent;
 Dynkin's $\pi$-$\lambda$ theorem; Tonelli's theorem;
}{that for every $i\in\hsset{1,2,\ldots,\mathcal R}$, $\ell\in\N_0$, $b\in\hsset{0,1}$ and every
 $\hsparen{\mathcal B\hsparen{\R^d}\otimes\mathcal G_{\ell,b,i}}$-measurable
 $g\colon\R^d\times\Omega\to\hsbrackets{0,\infty}$ it holds that
\begin{equation}\llabel{input-integration}
 \E\hsbrackets{g\hsparen{Z_{\ell,b,i}}}
 =\int_{\R^d}\E\hsbrackets{g\hsparen{w}}
 \hsparen{Z_{\ell,b,i}}_*\hsparen{\Prob}\hsparen{\dd w}\dott
\end{equation}}
\argument{\cref{set:sample:single-term.empirical-mean};
 the assumption that for all $i\in\hsset{1,2,\ldots,\mathcal R}$, $\ell\in\N_0$, $b\in\hsset{0,1}$ it holds that
 $\mathcal Z_{\ell,k,b,i}$, $k\in\hsset{1,2,\ldots,2^\ell}$, are \iid;
 the assumption that for all $i\in\hsset{1,2,\ldots,\mathcal R}$, $\ell\in\N_0$, $b\in\hsset{0,1}$ it holds that
 $\hsparen{\mathcal Z_{\ell,1,b,i}}_*\hsparen{\Prob}=X_*\hsparen{\Prob}$;
}{that for all $i\in\hsset{1,2,\ldots,\mathcal R}$, $\ell\in\N_0$, $b\in\hsset{0,1}$ it holds that
\begin{equation}\llabel{input-mean-law}
 \hsparen{Z_{\ell,b,i}}_*\hsparen{\Prob}=\hsparen{Z_{\ell,0,1}}_*\hsparen{\Prob}\dott
\end{equation}}
\argument{\cref{set:sample:single-term.observer-law};
 the assumption that for all $i\in\hsset{1,2,\ldots,\mathcal R}$, $\ell\in\N_0$, $b\in\hsset{0,1}$, $w\in\R^d$ it holds that
 $\mathsf H_{\ell,k,b,i}\hsparen{w}$, $k\in\hsset{1,2,\ldots,2^\ell}$, are \iid;
}{that for all $i\in\hsset{1,2,\ldots,\mathcal R}$, $\ell\in\N_0$, $b\in\hsset{0,1}$, $w\in\R^d$,
 $F_1,F_2,\ldots,F_{2^\ell}\in\mathcal B\hsparen{\R^{\mathfrak d}}$ it holds that
\begin{equation}\llabel{fixed-input-law}
 \Prob\hsparen[\Bigg]{\bigcap_{k=1}^{2^\ell}\hsset{\mathsf H_{\ell,k,b,i}\hsparen{w}\in F_k}}
 =\prod_{k=1}^{2^\ell}\Prob\hsparen{\mathcal H\hsparen{w}\in F_k}\dott
\end{equation}}
\argument{\cref{set:sample:single-term.level-values}; \lref{input-integration}; \lref{input-mean-law}; \lref{fixed-input-law};
 the assumption that for all $i\in\hsset{1,2,\ldots,\mathcal R}$, $\ell\in\N_0$, $b\in\hsset{0,1}$, $k\in\hsset{1,2,\ldots,2^\ell}$ it holds that
 $\mathsf H_{\ell,k,b,i}$ is $\hsparen{\mathcal B\hsparen{\R^d}\otimes\mathcal G_{\ell,b,i}}/\mathcal B\hsparen{\R^{\mathfrak d}}$-measurable;
}{that for every $i\in\hsset{1,2,\ldots,\mathcal R}$, $\ell\in\N_0$ and every
 Borel measurable $f\colon\R^{\mathfrak d}\to\hsbrackets{0,\infty}$ it holds that
\begin{equation}\llabel{level-integration}
 \E\hsbrackets{f\circ P_{\ell,i}}=\E\hsbrackets{f\circ Q_{\ell,i}}
 =\int_{\R^d}\E\hsbrackets[\bigg]{f\hsparen[\bigg]{2^{-\ell}\sum_{k=1}^{2^\ell}\mathsf H_{\ell,k,0,1}\hsparen{w}}}
 \hsparen{Z_{\ell,0,1}}_*\hsparen{\Prob}\hsparen{\dd w}\dott
\end{equation}}
\argument{\lref{data}; \lref{fixed-input-law}; \lref{level-integration}; Jensen's inequality;
}{that for all $i\in\hsset{1,2,\ldots,\mathcal R}$, $\ell\in\N_0$ it holds that
\begin{equation}\llabel{level-law-and-moment}
 \hsparen{Q_{\ell,i}}_*\hsparen{\Prob}=\hsparen{P_{\ell,i}}_*\hsparen{\Prob}=\hsparen{P_{\ell,1}}_*\hsparen{\Prob}
 \qquad\text{and}\qquad
 \LpNorm{P_{\ell,i}}_{L^2\hsparen{\Prob;\R^{\mathfrak d}}}\le\mathscr A\dott
\end{equation}}
\argument{\cref{set:sample:single-term.level-values}; \lref{data}; \lref{input-integration}; \lref{fixed-input-law};
 the assumption that for all $i\in\hsset{1,2,\ldots,\mathcal R}$, $\ell\in\N_0$, $k\in\hsset{1,2,\ldots,2^\ell}$ it holds that
 $\mathsf H_{\ell,k,0,i}$ is $\hsparen{\mathcal B\hsparen{\R^d}\otimes\mathcal G_{\ell,0,i}}/\mathcal B\hsparen{\R^{\mathfrak d}}$-measurable;
}{that for all $i\in\hsset{1,2,\ldots,\mathcal R}$, $\ell\in\N_0$ it holds that
\begin{equation}\llabel{level-variance}
 \begin{aligned}
 &\LpNorm{P_{\ell,i}-\mathbf{H}\circ Z_{\ell,0,i}}_{L^2\hsparen{\Prob;\R^{\mathfrak d}}}^2
 =2^{-\ell}\int_{\R^d}\E\hsbrackets{\hsabs{\mathcal H\hsparen{w}-\mathbf{H}\hsparen{w}}^2}
 \hsparen{Z_{\ell,0,i}}_*\hsparen{\Prob}\hsparen{\dd w}\\
 &=2^{-\ell}\int_{\R^d}\hsparen[\big]{\E\hsbrackets{\hsabs{\mathcal H\hsparen{w}}^2}
 -\hsabs{\mathbf{H}\hsparen{w}}^2}\hsparen{Z_{\ell,0,i}}_*\hsparen{\Prob}\hsparen{\dd w}
 \le2^{-\ell}\mathscr A^2\dott
 \end{aligned}
\end{equation}}
\argument{\cref{set:sample:single-term.empirical-mean}; \lref{lipschitz}; \lref{exponent-range}; \lref{level-variance};
 the assumption that $\LpNorm{X}_{L^{\mathfrak p_{j-1}}\hsparen{\Prob;\R^d}}\le M$;
 the assumption that for all $i\in\hsset{1,2,\ldots,\mathcal R}$, $\ell\in\N_0$ it holds that
 $\mathcal Z_{\ell,k,0,i}$, $k\in\hsset{1,2,\ldots,2^\ell}$, are \iid;
 the assumption that for all $i\in\hsset{1,2,\ldots,\mathcal R}$, $\ell\in\N_0$ it holds that
 $\hsparen{\mathcal Z_{\ell,1,0,i}}_*\hsparen{\Prob}=X_*\hsparen{\Prob}$;
 \cref{lem:sample:mean} (applied for every $i\in\hsset{1,2,\ldots,\mathcal R}$, $\ell\in\N_0$ with $p\curvearrowleft \mathfrak p_{j-1}$, $m\curvearrowleft 2^\ell$, $\mathcal E\curvearrowleft \R^d$,
 $\hsparen{\mathcal Z_k}_{k\in\hsset{1,2,\ldots,m}}\curvearrowleft \hsparen{\mathcal Z_{\ell,k,0,i}}_{k\in\hsset{1,2,\ldots,2^\ell}}$
 in the notation of \cref{lem:sample:mean}); Jensen's inequality; the triangle inequality;
}{that for all $i\in\hsset{1,2,\ldots,\mathcal R}$, $\ell\in\N_0$ it holds that
\begin{equation}\llabel{level-error}
 \begin{aligned}
 \LpNorm{P_{\ell,i}-\mathbf{H}\hsparen{\E\hsbrackets{X}}}_{L^{\mathfrak p_{j-1}}\hsparen{\Prob;\R^{\mathfrak d}}}
 &\le\mathscr A 2^{-\ell/2}+L\LpNorm{Z_{\ell,0,i}-\E\hsbrackets{X}}_{L^{\mathfrak p_{j-1}}\hsparen{\Prob;\R^d}}\\
 &\le\mathscr A 2^{-\ell/2}+2LM2^{\ell/\mathfrak p_{j-1}-\ell}
 \le\hsparen{2LM+\mathscr A}2^{\ell/\mathfrak p_{j-1}-\ell}\dott
 \end{aligned}
\end{equation}}
\argument{\cref{set:sample:single-term.increment-definition}; \lref{exponent-range}; \lref{level-law-and-moment}; \lref{level-error};
 Jensen's inequality; the triangle inequality;
}{that for all $i\in\hsset{1,2,\ldots,\mathcal R}$, $\ell\in\N_0$ it holds that
\begin{equation}\llabel{increment-bound}
 \begin{aligned}
 \LpNorm{\Delta_{\ell,i}}_{L^{\mathfrak p_j}\hsparen{\Prob;\R^{\mathfrak d}}}
 &\le\mathscr A\mathbf1_{\hsset{0}}\hsparen{\ell}
 +\hsparen{2LM+\mathscr A}\hsparen{1+2^{1-1/\mathfrak p_{j-1}}}
 2^{\ell/\mathfrak p_{j-1}-\ell}\mathbf1_{\N}\hsparen{\ell}\\
 &\le3\hsparen{2LM+\mathscr A}2^{\ell/\mathfrak p_{j-1}-\ell}\dott
 \end{aligned}
\end{equation}}
\argument{the assumption that for all $i\in\hsset{1,2,\ldots,\mathcal R}$, $\ell\in\N_0$ it holds that
 $\Prob\hsparen{\mathcal J_i=\ell}=\hsparen{1-q}q^\ell$;
 the assumption that $\mathcal A_1,\mathcal A_2,\ldots,\mathcal A_{\mathcal R},\allowbreak
 \sigma\hsparen{\mathcal J_1},\sigma\hsparen{\mathcal J_2},\ldots,\sigma\hsparen{\mathcal J_{\mathcal R}}$ are independent;
}{that for all $\ell_1,\ell_2,\ldots,\ell_{\mathcal R}\in\N_0$,
 $E_1\in\mathcal A_1$, $E_2\in\mathcal A_2$, $\ldots$, $E_{\mathcal R}\in\mathcal A_{\mathcal R}$ it holds that
\begin{equation}\llabel{level-events}
 \Prob\hsparen[\Bigg]{\bigcap_{i=1}^{\mathcal R}\hsparen{E_i\cap\hsset{\mathcal J_i=\ell_i}}}
 =\prod_{i=1}^{\mathcal R}\hsbrackets{\Prob\hsparen{E_i}\hsparen{1-q}q^{\ell_i}}\dott
\end{equation}}
\argument{\cref{set:sample:single-term.data-sigma-algebra}; \cref{set:sample:single-term.empirical-mean}; \cref{set:sample:single-term.level-values}; \cref{set:sample:single-term.increment-definition}; \cref{set:sample:single-term.average-output};
 the assumption that for all $i\in\hsset{1,2,\ldots,\mathcal R}$, $\ell\in\N_0$, $b\in\hsset{0,1}$, $k\in\hsset{1,2,\ldots,2^\ell}$ it holds that
 $\mathsf H_{\ell,k,b,i}$ is $\hsparen{\mathcal B\hsparen{\R^d}\otimes\mathcal G_{\ell,b,i}}/\mathcal B\hsparen{\R^{\mathfrak d}}$-measurable;
}{that for all $i\in\hsset{1,2,\ldots,\mathcal R}$ it holds that
\begin{equation}\llabel{count-measurability}
 \sigma\hsparen{\Delta_{\ell,i}\colon\ell\in\N_0}\subseteq\mathcal A_i
 \qquad\text{and}\qquad
 \sigma\hsparen{\mathcal J_1,\mathcal J_2,\ldots,\mathcal J_{\mathcal R},\mathcal M}
 =\sigma\hsparen{\mathcal J_1,\mathcal J_2,\ldots,\mathcal J_{\mathcal R}}\dott
\end{equation}}
\argument{\cref{set:sample:single-term.data-sigma-algebra}; \lref{level-events}; \lref{count-measurability};
 the fact that $\sigma\hsparen{\bigcup_{i=1}^{\mathcal R}\mathcal A_i}
 =\sigma\hsparen{\hsset{\bigcap_{i=1}^{\mathcal R}E_i\colon E_1\in\mathcal A_1,E_2\in\mathcal A_2,\ldots,E_{\mathcal R}\in\mathcal A_{\mathcal R}}}$;
 Dynkin's $\pi$-$\lambda$ theorem;
}{\lref{independence}\dott}
\startnewargseq
\argument{\cref{set:sample:single-term.increment-definition}; \lref{level-law-and-moment};
 the assumption that for all $i\in\hsset{1,2,\ldots,\mathcal R}$, $\ell\in\N$ it holds that $P_{\ell,i}$ and $Q_{\ell-1,i}$ are independent;
}{that for all $i\in\hsset{1,2,\ldots,\mathcal R}$, $\ell\in\N_0$ it holds that
\begin{equation}\llabel{increment-law}
 \hsparen{\Delta_{\ell,i}}_*\hsparen{\Prob}=\hsparen{\Delta_{\ell,1}}_*\hsparen{\Prob}\dott
\end{equation}}
\argument{\lref{level-events}; \lref{count-measurability}; \lref{increment-law};
 Tonelli's theorem;
}{that for all $F_1,F_2,\ldots,F_{\mathcal R}\in\mathcal B\hsparen{\R^{\mathfrak d}}$ it holds that
\begin{equation}\llabel{iid-outputs}
 \begin{aligned}
 &\Prob\hsparen[\Bigg]{\bigcap_{i=1}^{\mathcal R}
    \hsset[\bigg]{\frac{\Delta_{\mathcal J_i,i}}{\hsparen{1-q}q^{\mathcal J_i}}\in F_i}}\\
 &=\prod_{i=1}^{\mathcal R}\hsbrackets[\Bigg]{\sum_{\ell=0}^{\infty}\hsparen{1-q}q^\ell
    \Prob\hsparen[\bigg]{\frac{\Delta_{\ell,1}}{\hsparen{1-q}q^\ell}\in F_i}}
 =\prod_{i=1}^{\mathcal R}\Prob\hsparen[\bigg]{\frac{\Delta_{\mathcal J_1,1}}{\hsparen{1-q}q^{\mathcal J_1}}\in F_i}\dott
 \end{aligned}
\end{equation}}
\argument{\lref{eq:sample:modulus-normalization};
 \lref{geometric-exponent}; \lref{geometric-factor}; \lref{increment-bound}; \lref{iid-outputs};
  Tonelli's theorem;
}{that
\begin{equation}\llabel{eq:modulus-bound}
 \begin{aligned}
 &\LpNorm[\bigg]{\frac{\Delta_{\mathcal J_1,1}}{\hsparen{1-q}q^{\mathcal J_1}}}_{L^{\mathfrak p_j}\hsparen{\Prob;\R^{\mathfrak d}}}
 =\hsparen[\bigg]{\sum_{\ell=0}^{\infty}\hsbrackets{\hsparen{1-q}q^\ell}^{1-\mathfrak p_j}
        \E\hsbrackets{\hsabs{\Delta_{\ell,1}}^{\mathfrak p_j}}}^{1/\mathfrak p_j}\\
 &\le 3\hsparen{2LM+\mathscr A}
 \hsparen[\bigg]{\frac{\hsparen{1-q}^{1-\mathfrak p_j}}
 {1-2^{\mathfrak p_j/\mathfrak p_{j-1}-\mathfrak p_j}q^{1-\mathfrak p_j}}}^{1/\mathfrak p_j}
 \le 3\hsparen{2LM+\mathscr A}\hsparen[\bigg]{\frac{32n}{\theta}}^{1/\mathfrak p_j}
 \le\mathfrak B\dott
 \end{aligned}
\end{equation}}
\argument{\lref{exponent-range}; \lref{increment-bound}; Jensen's inequality;
}{that
\begin{equation}\llabel{absolute-convergence}
 \sum_{\ell=0}^\infty\E\hsbrackets{\hsabs{\Delta_{\ell,1}}}
 \le 3\hsparen{2LM+\mathscr A}\sum_{\ell=0}^\infty 2^{\ell/\mathfrak p_{j-1}-\ell}
 =\frac{3\hsparen{2LM+\mathscr A}}{1-2^{1/\mathfrak p_{j-1}-1}}<\infty\dott
\end{equation}}
\argument{\cref{set:sample:single-term.increment-definition}; \lref{exponent-range}; \lref{level-law-and-moment}; \lref{level-error};
 \lref{iid-outputs}; \lref{absolute-convergence}; Fubini's theorem; Jensen's inequality;
}{that
\begin{equation}\llabel{single-mean}
 \begin{aligned}
 \E\hsbrackets[\bigg]{\frac{\Delta_{\mathcal J_1,1}}{\hsparen{1-q}q^{\mathcal J_1}}}
 &=\sum_{\ell=0}^\infty\E\hsbrackets{\Delta_{\ell,1}}
 =\lim_{m\to\infty}\hsparen[\bigg]{\E\hsbrackets{P_{0,1}}
       +\sum_{\ell=1}^m\hsparen{\E\hsbrackets{P_{\ell,1}}-\E\hsbrackets{P_{\ell-1,1}}}}\\
 &=\lim_{m\to\infty}\E\hsbrackets{P_{m,1}}=\mathbf{H}\hsparen{\E\hsbrackets{X}}\dott
 \end{aligned}
\end{equation}}
\argument{\cref{set:sample:single-term.average-output}; \lref{iid-outputs}; \lref{single-mean};
}{\lref{output}\dott}
\startnewargseq
\argument{\cref{set:sample:single-term.average-output};\lref{data}; \lref{eq:sample:modulus-normalization}; \lref{exponent-range};
 \lref{iid-outputs}; \lref{eq:modulus-bound}; \lref{single-mean};
 \cref{lem:sample:mean} (applied with $p\curvearrowleft \mathfrak p_j$, $m\curvearrowleft \mathcal R$, $\mathcal E\curvearrowleft \R^{\mathfrak d}$,
 $\hsparen{\mathcal Z_i}_{i\in\hsset{1,2,\ldots,m}}\curvearrowleft \hsparen{\hsbrackets{\hsparen{1-q}q^{\mathcal J_i}}^{-1}\Delta_{\mathcal J_i,i}}_{i\in\hsset{1,2,\ldots,\mathcal R}}$
 in the notation of \cref{lem:sample:mean}); Jensen's inequality; the triangle inequality;
}{that
\begin{equation}\llabel{average-moment}
 \begin{aligned}
 \LpNorm{Y}_{L^{\mathfrak p_j}\hsparen{\Prob;\R^{\mathfrak d}}}
 &\le\hsabs{\mathbf{H}\hsparen{\E\hsbrackets{X}}}
      +\LpNorm{Y-\mathbf{H}\hsparen{\E\hsbrackets{X}}}_{L^{\mathfrak p_j}\hsparen{\Prob;\R^{\mathfrak d}}}\\
 &\le\mathscr A+2\mathfrak B\mathcal R^{-\hsparen{\mathfrak p_j-1}/\mathfrak p_j}
 \le2\mathscr A\dott
 \end{aligned}
\end{equation}}
\argument{\lref{eq:modulus-bound}; \lref{average-moment};
}{\lref{moment}\dott}
\end{aproof}

\begin{athm}{setting}{set:sample:antithetic}
Assume \cref{set:sample:levels},
let $X\colon\Omega\to\R^d$ be a \RV,
let $\hsparen{\Xi,\mathcal A}$ be a measurable space,
let $\mathcal H\colon\R^d\times\Xi\to\R^{\mathfrak d}$ be $\hsparen{\mathcal B\hsparen{\R^d}\otimes\mathcal A}/\mathcal B\hsparen{\R^{\mathfrak d}}$-measurable,
for every $i\in\N$ let $\xi_i\colon\Omega\to\Xi$ be a \RV,
assume for all $i\in\N$ that $\hsparen{\xi_i}_*\hsparen{\Prob}=\hsparen{\xi_1}_*\hsparen{\Prob}$,
for every $i\in\N$ let $\mathcal Z_{i,k}\colon\Omega\to\R^d$, $k\in\N$, be \iid\ \RVs\ with
$\hsparen{\mathcal Z_{i,1}}_*\hsparen{\Prob}=X_*\hsparen{\Prob}$,
and assume that $\mathcal J_i$, $\xi_i$, and $\hsparen{\mathcal Z_{i,1},\mathcal Z_{i,2},\ldots}$ are independent,
and for every $i,\ell\in\N$ let $u_{\ell,i}\colon\Omega\to\R^d$ and
$v_{\ell,i}\colon\Omega\to\R^d$ satisfy
\begin{equation}\llabel{half-means}
 u_{\ell,i}=2^{1-\ell}\sum_{k=1}^{2^{\ell-1}}\mathcal Z_{i,k}
 \qquad\text{and}\qquad
 v_{\ell,i}=2^{1-\ell}\sum_{k=2^{\ell-1}+1}^{2^\ell}\mathcal Z_{i,k}
\end{equation}
and let $\Delta_{\ell,i}\colon\Omega\to\R^{\mathfrak d}$ satisfy
\begin{equation}\llabel{positive-increment}
 \Delta_{\ell,i}
 =\mathcal H\hsparen[\bigg]{\frac{u_{\ell,i}+v_{\ell,i}}{2},\xi_i}
 -\frac{\mathcal H\hsparen{u_{\ell,i},\xi_i}
              +\mathcal H\hsparen{v_{\ell,i},\xi_i}}{2}\ifnocf.
\end{equation}
\cfload[.]
\end{athm}

\begin{athm}{lemma}{lem:sample:antithetic}
Assume \cref{set:sample:antithetic},
let $\theta\in\hsparen{0,1}$, $n\in\N$, $j\in\hsset{1,2,\ldots,n}$,
$M,A,\mathfrak A,L\in\hsclosedopen{0,\infty}$,
assume $q\in\mathbb Q\cap\hsbrackets{2^{-1}-\hsparen{16n}^{-1}\theta,2^{-1}-\hsparen{32n}^{-1}\theta}$,
for every $k\in\hsset{0,1,\ldots,n}$ let $\mathfrak p_k=2-n^{-1}\theta k$,
assume $\LpNorm{X}_{L^{\mathfrak p_{j-1}}\hsparen{\Prob;\R^d}}\le M$,
let $\mathbf{H}\in C\hsparen{\R^d,\R^{\mathfrak d}}$,
assume for all $y\in\R^d$ that
\begin{equation}\llabel{eq:sample:antithetic-observer}
 \E\hsbrackets{\mathcal H\hsparen{y,\xi_1}}=\mathbf{H}\hsparen{y},\qquad
 \hsabs{\mathbf{H}\hsparen{y}}\le A,
 \qquad\text{and}\qquad
 \LpNorm{\mathcal H\hsparen{y,\xi_1}}_{L^2\hsparen{\Prob;\R^{\mathfrak d}}}\le\mathfrak A,
\end{equation}
assume for all $x,y\in\R^d$ that
\begin{equation}\llabel{eq:sample:antithetic-lipschitz}
 \LpNorm{\mathcal H\hsparen{x,\xi_1}-\mathcal H\hsparen{y,\xi_1}}_{L^2\hsparen{\Prob;\R^{\mathfrak d}}}
 \le L\hsabs{x-y},
\end{equation}
let $\mathfrak B\in\R$, $\mathcal R\in\N$ satisfy
\begin{equation}\llabel{eq:sample:antithetic-normalization}
 \mathfrak B=\hsparen{8L\max\hsset{1,M}+\max\hsset{1,A,\mathfrak A}}
 \hsparen[\bigg]{\frac{8e^2n}{\theta\ln2}}^{1/\mathfrak p_j}
 \quad\text{and}\quad
 \mathcal R=\hsceil[\bigg]{\hsparen[\bigg]{\frac{2\mathfrak B}{\max\hsset{1,A,\mathfrak A}}}^{\mathfrak p_j/\hsparen{\mathfrak p_j-1}}},
\end{equation}
for every $i\in\N$ let $\mathcal Z_{i,0}\colon\Omega\to\R^d$ be a \RV\ with
$\hsparen{\mathcal Z_{i,0}}_*\hsparen{\Prob}=X_*\hsparen{\Prob}$,
assume that $\mathcal Z_{i,0}$ and $\xi_i$ are independent,
and assume that $\mathcal J_i$ and $\hsparen{\xi_i,\mathcal Z_{i,0},\mathcal Z_{i,1},\ldots}$ are independent,
for every $i\in\N$ let $\Delta_{0,i}\colon\Omega\to\R^{\mathfrak d}$ satisfy
\begin{equation}\llabel{base-increment}
 \Delta_{0,i}=\mathcal H\hsparen{\mathcal Z_{i,0},\xi_i},
\end{equation}
assume that $\hsbrackets{\hsparen{1-q}q^{\mathcal J_i}}^{-1}\Delta_{\mathcal J_i,i}$, $i\in\N$, are \iid,
let $Y\colon\Omega\to\R^{\mathfrak d}$ satisfy
\begin{equation}\llabel{average-output}
 Y=\frac{1}{\mathcal R}\sum_{i=1}^{\mathcal R}
 \frac{\Delta_{\mathcal J_i,i}}{\hsparen{1-q}q^{\mathcal J_i}},
\end{equation}
and let $\mathcal M\colon\Omega\to\N$ and $\mathfrak N\colon\Omega\to\N$ satisfy
\begin{equation}\llabel{call-counts}
 \mathcal M=\sum_{i=1}^{\mathcal R}2^{\mathcal J_i}
 \qquad\text{and}\qquad
 \mathfrak N=\sum_{i=1}^{\mathcal R}\hsparen{1+2\mathbf1_{\N}\hsparen{\mathcal J_i}}\ifnocf.
\end{equation}
\cfload[.]
Then
\begin{enumerate}[label=(\roman*)]
\item\llabel{output} it holds that $\E\hsbrackets{Y}=\mathbf{H}\hsparen{\E\hsbrackets{X}}$,
\item\llabel{moment} it holds that
$\LpNorm[\big]{\frac{\Delta_{\mathcal J_1,1}}{\hsparen{1-q}q^{\mathcal J_1}}}_{L^{\mathfrak p_j}\hsparen{\Prob;\R^{\mathfrak d}}}
\le\mathfrak B$ and
$\LpNorm{Y}_{L^{\mathfrak p_j}\hsparen{\Prob;\R^{\mathfrak d}}}\le2\max\hsset{1,A,\mathfrak A}$,
\item\llabel{counts} it holds that $\E\hsbrackets{\mathcal M}=\mathcal R\hsparen{1-q}\hsparen{1-2q}^{-1}$,
\item\llabel{observer-counts} it holds that $\E\hsbrackets{\mathfrak N}=\mathcal R\hsparen{1+2q}$, and
\item\llabel{input-bound} it holds that
$\E\hsbrackets{\mathcal M}\le
\hsbrackets[\big]{10^6\theta^{-1}\hsparen{1+\frac{L\max\hsset{1,M}}{\max\hsset{1,A,\mathfrak A}}}}^{4/\hsparen{1-\theta}}
n^{\mathfrak p_j/\hsparen{\mathfrak p_j-1}}$.
\end{enumerate}
\cfout
\end{athm}
\begin{aproof}
\csname @cref@compressfalse\endcsname
\startnewargseq
\argument{
 the assumption that for all $k\in\hsset{0,1,\ldots,n}$ it holds that $\mathfrak p_k=2-n^{-1}\theta k$;
}{that
\begin{equation}\llabel{parameters}
 1<2-\theta\le\mathfrak p_j=\mathfrak p_{j-1}-\frac{\theta}{n}<\mathfrak p_{j-1}\le2\dott
\end{equation}}
\argument{the assumption that $q\in\hsbrackets{2^{-1}-\hsparen{16n}^{-1}\theta,2^{-1}-\hsparen{32n}^{-1}\theta}$;
 the fact that for all $t\in\hsclosedopen{0,1}$ it holds that $-\ln\hsparen{1-t}\le t/\hsparen{1-t}$;
}{that
\begin{equation}\llabel{log-bound}
 0<-\frac{\ln\hsparen{2q}}{\ln2}
 \le\frac{1-2q}{2q\ln2}
 \le\frac{\theta}{\hsparen{8n-\theta}\ln2}
 \le\frac{\theta}{4n}\dott
\end{equation}}
\argument{\lref{parameters}; \lref{log-bound};
}{that
\begin{equation}\llabel{exponent-gap}
 -\frac{\ln\hsparen{2^{\mathfrak p_j/\mathfrak p_{j-1}-\mathfrak p_j}q^{1-\mathfrak p_j}}}{\ln2}
 =\frac{\theta}{n\mathfrak p_{j-1}}+\frac{\hsparen{\mathfrak p_j-1}\ln\hsparen{2q}}{\ln2}
 \ge\frac{\theta}{2n}-\frac{\theta}{4n}=\frac{\theta}{4n}\dott
\end{equation}}
\argument{\lref{parameters}; \lref{log-bound}; \lref{exponent-gap};
 the fact that for all $t\in\hsopenclosed{0,\ln2}$ it holds that $1-e^{-t}\ge t/2$;
}{that
\begin{equation}\llabel{geometric-factor}
 \frac{\hsparen{1-q}^{1-\mathfrak p_j}}{1-2^{\mathfrak p_j/\mathfrak p_{j-1}-\mathfrak p_j}q^{1-\mathfrak p_j}}
 \le\frac{2}{1-2^{-\theta/\hsparen{4n}}}
 \le\frac{16n}{\theta\ln2}\le\frac{8e^2n}{\theta\ln2}\dott
\end{equation}}
\argument{\lref{eq:sample:antithetic-lipschitz}; \lref{parameters}; Jensen's inequality; the triangle inequality;
}{that for all $a,b,m\in\R^d$ with $m=2^{-1}\hsparen{a+b}$ it holds that
\begin{equation}\llabel{fixed-midpoint}
 \begin{aligned}
 &\LpNorm[\bigg]{\mathcal H\hsparen{m,\xi_1}
 -\frac{\mathcal H\hsparen{a,\xi_1}+\mathcal H\hsparen{b,\xi_1}}{2}}_{L^{\mathfrak p_{j-1}}\hsparen{\Prob;\R^{\mathfrak d}}}\\
 &\quad\le\frac{1}{2}\LpNorm{\mathcal H\hsparen{m,\xi_1}-\mathcal H\hsparen{a,\xi_1}}_{L^2\hsparen{\Prob;\R^{\mathfrak d}}}
        +\frac{1}{2}\LpNorm{\mathcal H\hsparen{m,\xi_1}-\mathcal H\hsparen{b,\xi_1}}_{L^2\hsparen{\Prob;\R^{\mathfrak d}}}\\
 &\quad\le\frac{L}{2}\hsparen{\hsabs{m-a}+\hsabs{m-b}}
 =\frac{L}{2}\hsabs{a-b}\dott
 \end{aligned}
\end{equation}}
\argument{\cref{set:sample:antithetic.half-means}; \cref{set:sample:antithetic.positive-increment}; \lref{fixed-midpoint};
 the assumption that for all $i\in\N$ it holds that $\hsparen{\xi_i}_*\hsparen{\Prob}=\hsparen{\xi_1}_*\hsparen{\Prob}$;
 the assumption that for all $i\in\N$ it holds that $\hsparen{\mathcal Z_{i,1},\mathcal Z_{i,2},\ldots}$ and $\xi_i$ are independent; Fubini's theorem;
}{that for all $i,\ell\in\N$ it holds that
\begin{equation}\llabel{midpoint-integration}
 \begin{aligned}
 \E\hsbrackets{\hsabs{\Delta_{\ell,i}}^{\mathfrak p_{j-1}}}
 &=\int_{\hsparen{\R^d}^2}
 \E\hsbrackets[\Bigg]{\hsabs[\bigg]{\mathcal H\hsparen[\bigg]{\frac{a+b}{2},\xi_1}
 -\frac{\mathcal H\hsparen{a,\xi_1}+\mathcal H\hsparen{b,\xi_1}}{2}}^{\mathfrak p_{j-1}}}
 \hsparen{u_{\ell,i},v_{\ell,i}}_*\hsparen{\Prob}\hsparen{\dd\hsparen{a,b}}\\
 &\le\hsparen[\bigg]{\frac{L}{2}}^{\mathfrak p_{j-1}}
 \E\hsbrackets{\hsabs{u_{\ell,i}-v_{\ell,i}}^{\mathfrak p_{j-1}}}\dott
 \end{aligned}
\end{equation}}
\argument{\cref{set:sample:antithetic.half-means};
}{that for all $i,\ell\in\N$ it holds that
\begin{equation}\llabel{full-mean}
 u_{1,i}=\mathcal Z_{i,1}
 \qquad\text{and}\qquad
 u_{\ell+1,i}=2^{-\ell}\sum_{k=1}^{2^\ell}\mathcal Z_{i,k}
 =\frac{u_{\ell,i}+v_{\ell,i}}{2}\dott
\end{equation}}
\argument{\lref{parameters}; \lref{full-mean};
 the assumption that for all $i\in\N$ it holds that $\mathcal Z_{i,k}$, $k\in\N$, are \iid;
 the assumption that for all $i\in\N$ it holds that $\hsparen{\mathcal Z_{i,1}}_*\hsparen{\Prob}=X_*\hsparen{\Prob}$;
 the assumption that $\LpNorm{X}_{L^{\mathfrak p_{j-1}}\hsparen{\Prob;\R^d}}\le M$;
 \cref{lem:sample:mean} (applied for every $i\in\N$, $\ell\in\N_0$ with $p\curvearrowleft \mathfrak p_{j-1}$, $m\curvearrowleft 2^\ell$, $\mathcal E\curvearrowleft \R^d$,
 $\hsparen{\mathcal Z_k}_{k\in\hsset{1,2,\ldots,m}}\curvearrowleft \hsparen{\mathcal Z_{i,k}}_{k\in\hsset{1,2,\ldots,2^\ell}}$
 in the notation of \cref{lem:sample:mean});
}{that for all $i\in\N$, $\ell\in\N_0$ it holds that
\begin{equation}\llabel{full-mean-error}
 \LpNorm{u_{\ell+1,i}-\E\hsbrackets{X}}_{L^{\mathfrak p_{j-1}}\hsparen{\Prob;\R^d}}
 \le 2M2^{\ell/\mathfrak p_{j-1}-\ell}\dott
\end{equation}}
\argument{\cref{set:sample:antithetic.half-means};
 the assumption that for all $i\in\N$ it holds that $\mathcal Z_{i,k}$, $k\in\N$, are \iid;
}{that for all $i,\ell\in\N$ it holds that
\begin{equation}\llabel{half-mean-laws}
 \hsparen{u_{\ell,i}}_*\hsparen{\Prob}
 =\hsparen{v_{\ell,i}}_*\hsparen{\Prob}\dott
\end{equation}}
\argument{\lref{midpoint-integration}; \lref{full-mean-error}; \lref{half-mean-laws};
 the triangle inequality;
}{that for all $i,\ell\in\N$ it holds that
\begin{equation}\llabel{positive-increment}
 \begin{aligned}
 \LpNorm{\Delta_{\ell,i}}_{L^{\mathfrak p_{j-1}}\hsparen{\Prob;\R^{\mathfrak d}}}
 &\le \frac{L}{2}
 \LpNorm{u_{\ell,i}-v_{\ell,i}}_{L^{\mathfrak p_{j-1}}\hsparen{\Prob;\R^d}}\\
 &\le L\LpNorm{u_{\ell,i}-\E\hsbrackets{X}}_{L^{\mathfrak p_{j-1}}\hsparen{\Prob;\R^d}}
 \le 2LM2^{\hsparen{\ell-1}/\mathfrak p_{j-1}-\hsparen{\ell-1}}\dott
 \end{aligned}
\end{equation}}
\argument{\lref{eq:sample:antithetic-observer}; \lref{base-increment};
 the assumption that for all $i\in\N$ it holds that $\xi_i$ and $\mathcal Z_{i,0}$ are independent;
 the assumption that for all $i\in\N$ it holds that $\hsparen{\xi_i}_*\hsparen{\Prob}=\hsparen{\xi_1}_*\hsparen{\Prob}$;
 the assumption that for all $i\in\N$ it holds that $\hsparen{\mathcal Z_{i,0}}_*\hsparen{\Prob}=X_*\hsparen{\Prob}$;
 Fubini's theorem;
}{that for all $i\in\N$ it holds that
\begin{equation}\llabel{base-moment}
 \LpNorm{\Delta_{0,i}}_{L^2\hsparen{\Prob;\R^{\mathfrak d}}}^2
 =\int_{\R^d}\E\hsbrackets{\hsabs{\mathcal H\hsparen{y,\xi_1}}^2}
 X_*\hsparen{\Prob}\hsparen{\dd y}\le\mathfrak A^2\dott
\end{equation}}
\argument{\lref{parameters}; \lref{positive-increment}; \lref{base-moment};
 Jensen's inequality;
}{that for all $i\in\N$, $\ell\in\N_0$ it holds that
\begin{equation}\llabel{eq:sample:antithetic-increments}
 \LpNorm{\Delta_{\ell,i}}_{L^{\mathfrak p_j}\hsparen{\Prob;\R^{\mathfrak d}}}
 \le\LpNorm{\Delta_{\ell,i}}_{L^{\mathfrak p_{j-1}}\hsparen{\Prob;\R^{\mathfrak d}}}
 \le\hsparen{8L\max\hsset{1,M}+\max\hsset{1,A,\mathfrak A}}2^{\ell/\mathfrak p_{j-1}-\ell}\dott
\end{equation}}
\argument{the assumption that for all $i\in\N$, $\ell\in\N_0$ it holds that
 $\Prob\hsparen{\mathcal J_i=\ell}=\hsparen{1-q}q^\ell$; \cref{set:sample:antithetic.half-means};
 \cref{set:sample:antithetic.positive-increment}; \lref{base-increment};
 the assumption that $\mathcal J_1$ and $\hsparen{\xi_1,\mathcal Z_{1,0},\mathcal Z_{1,1},\ldots}$ are independent;
}{that for all $\ell\in\N_0$, $F\in\mathcal B\hsparen{\R^{\mathfrak d}}$ it holds that
\begin{equation}\llabel{selected-increment-law}
 \Prob\hsparen{\hsset{\mathcal J_1=\ell}\cap\hsset{\Delta_{\ell,1}\in F}}
 =\hsparen{1-q}q^\ell\Prob\hsparen{\Delta_{\ell,1}\in F}\dott
\end{equation}}
\argument{\lref{eq:sample:antithetic-normalization}; \lref{geometric-factor};
 \lref{eq:sample:antithetic-increments}; \lref{selected-increment-law}; Tonelli's theorem;
}{that
\begin{equation}\llabel{single-moment}
 \begin{aligned}
 &\LpNorm[\bigg]{\frac{\Delta_{\mathcal J_1,1}}{\hsparen{1-q}q^{\mathcal J_1}}}_{L^{\mathfrak p_j}\hsparen{\Prob;\R^{\mathfrak d}}}
 =\hsparen[\bigg]{\sum_{\ell=0}^{\infty}\hsbrackets{\hsparen{1-q}q^\ell}^{1-\mathfrak p_j}
 \E\hsbrackets{\hsabs{\Delta_{\ell,1}}^{\mathfrak p_j}}}^{1/\mathfrak p_j}\\
 &\le\hsparen{8L\max\hsset{1,M}+\max\hsset{1,A,\mathfrak A}}
 \hsparen[\bigg]{\frac{\hsparen{1-q}^{1-\mathfrak p_j}}
 {1-2^{\mathfrak p_j/\mathfrak p_{j-1}-\mathfrak p_j}q^{1-\mathfrak p_j}}}^{1/\mathfrak p_j}
 \le\mathfrak B\dott
 \end{aligned}
\end{equation}}
\argument{\cref{set:sample:antithetic.half-means}; \cref{set:sample:antithetic.positive-increment};
 \lref{eq:sample:antithetic-observer}; \lref{base-increment}; \lref{full-mean}; \lref{half-mean-laws};
 the fact that $\hsparen{\mathcal Z_{1,0}}_*\hsparen{\Prob}=\hsparen{\mathcal Z_{1,1}}_*\hsparen{\Prob}$;
 the assumption that $\xi_1$ and $\mathcal Z_{1,0}$ are independent;
 the assumption that $\xi_1$ and $\hsparen{\mathcal Z_{1,1},\mathcal Z_{1,2},\ldots}$ are independent; Fubini's theorem;
}{that for all $\ell\in\N$ it holds that
$\E\hsbrackets{\Delta_{0,1}}=\E\hsbrackets{\mathbf{H}\hsparen{\mathcal Z_{1,0}}}=\E\hsbrackets{\mathbf{H}\hsparen{u_{1,1}}}$ and
\begin{gather}\llabel{increment-expectations}
 \E\hsbrackets{\Delta_{\ell,1}}=\E\hsbrackets{\mathbf{H}\hsparen{u_{\ell+1,1}}}
 -\frac{\E\hsbrackets{\mathbf{H}\hsparen{u_{\ell,1}}}
       +\E\hsbrackets{\mathbf{H}\hsparen{v_{\ell,1}}}}{2}
 =\E\hsbrackets{\mathbf{H}\hsparen{u_{\ell+1,1}}}-\E\hsbrackets{\mathbf{H}\hsparen{u_{\ell,1}}}\dott
\end{gather}}
\argument{\lref{eq:sample:antithetic-observer}; \lref{eq:sample:antithetic-lipschitz}; Jensen's inequality;
}{that for all $x,y\in\R^d$ it holds that
\begin{equation}\llabel{mean-lipschitz}
 \hsabs{\mathbf{H}\hsparen{x}-\mathbf{H}\hsparen{y}}
 =\hsabs{\E\hsbrackets{\mathcal H\hsparen{x,\xi_1}-\mathcal H\hsparen{y,\xi_1}}}
 \le L\hsabs{x-y}\dott
\end{equation}}
\argument{\lref{full-mean-error}; \lref{mean-lipschitz}; Jensen's inequality;
}{that for all $\ell\in\N_0$ it holds that
\begin{equation}\llabel{mean-limit}
 \hsabs{\E\hsbrackets{\mathbf{H}\hsparen{u_{\ell+1,1}}}-\mathbf{H}\hsparen{\E\hsbrackets{X}}}
 \le L\E\hsbrackets{\hsabs{u_{\ell+1,1}-\E\hsbrackets{X}}}
 \le 2LM2^{\ell/\mathfrak p_{j-1}-\ell}\dott
\end{equation}}
\argument{\lref{parameters}; \lref{eq:sample:antithetic-increments}; Jensen's inequality;
}{that
\begin{equation}\llabel{absolute-convergence}
 \begin{aligned}
 \sum_{\ell=0}^{\infty}\E\hsbrackets{\hsabs{\Delta_{\ell,1}}}
 &\le\hsparen{8L\max\hsset{1,M}+\max\hsset{1,A,\mathfrak A}}\sum_{\ell=0}^{\infty}2^{\ell/\mathfrak p_{j-1}-\ell}\\
 &=\frac{8L\max\hsset{1,M}+\max\hsset{1,A,\mathfrak A}}{1-2^{1/\mathfrak p_{j-1}-1}}<\infty\dott
 \end{aligned}
\end{equation}}
\argument{\lref{parameters}; \lref{selected-increment-law}; \lref{increment-expectations};
 \lref{mean-limit}; \lref{absolute-convergence}; Fubini's theorem;
}{that
\begin{equation}\llabel{single-mean}
 \begin{aligned}
 \E\hsbrackets[\bigg]{\frac{\Delta_{\mathcal J_1,1}}{\hsparen{1-q}q^{\mathcal J_1}}}
 =\sum_{\ell=0}^{\infty}\frac{\E\hsbrackets{\mathbf1_{\hsset{\mathcal J_1=\ell}}\Delta_{\ell,1}}}{\hsparen{1-q}q^\ell}
 =\sum_{\ell=0}^{\infty}\E\hsbrackets{\Delta_{\ell,1}}=\lim_{m\to\infty}\E\hsbrackets{\mathbf{H}\hsparen{u_{m+1,1}}}
 =\mathbf{H}\hsparen{\E\hsbrackets{X}}\dott
 \end{aligned}
\end{equation}}
\argument{\lref{average-output}; \lref{single-mean};
 the assumption that $\hsbrackets{\hsparen{1-q}q^{\mathcal J_i}}^{-1}\Delta_{\mathcal J_i,i}$, $i\in\N$, are \iid;
}{\lref{output}\dott}
\startnewargseq
\argument{\lref{eq:sample:antithetic-observer}; \lref{eq:sample:antithetic-normalization}; \lref{average-output}; \lref{parameters};
 \lref{single-moment}; \lref{single-mean};
 the assumption that $\hsbrackets{\hsparen{1-q}q^{\mathcal J_i}}^{-1}\Delta_{\mathcal J_i,i}$, $i\in\N$, are \iid;
 \cref{lem:sample:mean} (applied with $p\curvearrowleft \mathfrak p_j$, $m\curvearrowleft \mathcal R$, $\mathcal E\curvearrowleft \R^{\mathfrak d}$,
 $\hsparen{\mathcal Z_i}_{i\in\hsset{1,2,\ldots,m}}\curvearrowleft \hsparen{\hsbrackets{\hsparen{1-q}q^{\mathcal J_i}}^{-1}\Delta_{\mathcal J_i,i}}_{i\in\hsset{1,2,\ldots,\mathcal R}}$
 in the notation of \cref{lem:sample:mean}); the triangle inequality;
}{that
\begin{equation}\llabel{average-moment}
 \begin{aligned}
 \LpNorm{Y}_{L^{\mathfrak p_j}\hsparen{\Prob;\R^{\mathfrak d}}}
 &\le\hsabs{\mathbf{H}\hsparen{\E\hsbrackets{X}}}
 +\LpNorm{Y-\mathbf{H}\hsparen{\E\hsbrackets{X}}}_{L^{\mathfrak p_j}\hsparen{\Prob;\R^{\mathfrak d}}}\\
 &\le A+2\mathfrak B\mathcal R^{-\hsparen{\mathfrak p_j-1}/\mathfrak p_j}
 \le A+\max\hsset{1,A,\mathfrak A}\le2\max\hsset{1,A,\mathfrak A}\dott
 \end{aligned}
\end{equation}}
\argument{\lref{single-moment}; \lref{average-moment};
}{\lref{moment}\dott}
\startnewargseq
\argument{the assumption that for all $i\in\N$, $\ell\in\N_0$ it holds that
 $\Prob\hsparen{\mathcal J_i=\ell}=\hsparen{1-q}q^\ell$; \lref{call-counts};
 the fact that $0<q<2^{-1}$; Tonelli's theorem;
}{that
\begin{gather}
 \E\hsbrackets{\mathcal M}
 =\sum_{i=1}^{\mathcal R}\sum_{\ell=0}^\infty 2^\ell\Prob\hsparen{\mathcal J_i=\ell}
 =\mathcal R\hsparen{1-q}\sum_{\ell=0}^\infty\hsparen{2q}^\ell
 =\frac{\mathcal R\hsparen{1-q}}{1-2q}\notag\\
 \llabel{expected-counts}
 \text{and}\qquad \E\hsbrackets{\mathfrak N}
 =\mathcal R+2\sum_{i=1}^{\mathcal R}\Prob\hsparen{\mathcal J_i\ge1}
 =\mathcal R+2\sum_{i=1}^{\mathcal R}\hsbrackets{1-\Prob\hsparen{\mathcal J_i=0}}
 =\mathcal R\hsparen{1+2q}\dott
\end{gather}}
\argument{\lref{expected-counts};}{\lref{counts,observer-counts}\dott}
\startnewargseq
\argument{\lref{eq:sample:antithetic-normalization}; \lref{parameters};
}{that
\begin{equation}\llabel{normalization-base}
 \begin{aligned}
 1\le\frac{2\mathfrak B}{\max\hsset{1,A,\mathfrak A}}
 &=2\hsparen[\bigg]{1+\frac{8L\max\hsset{1,M}}{\max\hsset{1,A,\mathfrak A}}}
 \hsparen[\bigg]{\frac{8e^2}{\theta\ln2}}^{1/\mathfrak p_j}n^{1/\mathfrak p_j}\\
 &\le\frac{128e^2}{\theta\ln2}
 \hsparen[\bigg]{1+\frac{L\max\hsset{1,M}}{\max\hsset{1,A,\mathfrak A}}}n^{1/\mathfrak p_j}\le 10^6\theta^{-1}\hsparen[\bigg]{1+\frac{L\max\hsset{1,M}}{\max\hsset{1,A,\mathfrak A}}}n^{1/\mathfrak p_j}\dott
 \end{aligned}
\end{equation}}
\argument{\lref{eq:sample:antithetic-normalization}; \lref{parameters}; \lref{normalization-base};
 the fact that for all $a\in\hsclosedopen{1,\infty}$ it holds that $\hsceil{a}\le2a$;
}{that
\begin{equation}\llabel{replication-bound}
 \begin{aligned}
 \mathcal R&\le2\hsparen[\bigg]{\frac{2\mathfrak B}{\max\hsset{1,A,\mathfrak A}}}^{\mathfrak p_j/\hsparen{\mathfrak p_j-1}}\le2\hsbrackets[\bigg]{10^6\theta^{-1}\hsparen[\bigg]{1+\frac{L\max\hsset{1,M}}{\max\hsset{1,A,\mathfrak A}}}}^{\mathfrak p_j/\hsparen{\mathfrak p_j-1}}
 n^{1/\hsparen{\mathfrak p_j-1}}\\
 &\le2\hsbrackets[\bigg]{10^6\theta^{-1}\hsparen[\bigg]{1+\frac{L\max\hsset{1,M}}{\max\hsset{1,A,\mathfrak A}}}}^{2/\hsparen{1-\theta}}
 n^{1/\hsparen{\mathfrak p_j-1}}\dott
 \end{aligned}
\end{equation}}
\argument{\lref{expected-counts}; \lref{replication-bound};
 the assumption that $q\in\hsbrackets{2^{-1}-\hsparen{16n}^{-1}\theta,2^{-1}-\hsparen{32n}^{-1}\theta}$;
 the fact that $32\theta^{-1}\le\hsparen{10^6\theta^{-1}}^{2/\hsparen{1-\theta}}$;
}{that
\begin{equation}\llabel{input-count-estimate}
 \begin{aligned}
 \E\hsbrackets{\mathcal M}
 &=\frac{\mathcal R\hsparen{1-q}}{1-2q}
 \le\frac{16n}{\theta}\mathcal R\le\frac{32}{\theta}
 \hsbrackets[\bigg]{10^6\theta^{-1}\hsparen[\bigg]{1+\frac{L\max\hsset{1,M}}{\max\hsset{1,A,\mathfrak A}}}}^{2/\hsparen{1-\theta}}
 n^{\mathfrak p_j/\hsparen{\mathfrak p_j-1}}\\
 &\le\hsbrackets[\bigg]{10^6\theta^{-1}\hsparen[\bigg]{1+\frac{L\max\hsset{1,M}}{\max\hsset{1,A,\mathfrak A}}}}^{4/\hsparen{1-\theta}}
 n^{\mathfrak p_j/\hsparen{\mathfrak p_j-1}}\dott
 \end{aligned}
\end{equation}}
\argument{\lref{input-count-estimate};}{\lref{input-bound}\dott}
\end{aproof}

\begin{athm}{lemma}{lem:sample:centered}
Assume \cref{set:sample:single-term}, let $\theta\in\hsparen{0,1}$, $n\in\N$, $j\in\hsset{1,2,\ldots,n}$,
$K,M\in\hsclosedopen{0,\infty}$, $\mathscr A\in\hsclosedopen{1,\infty}$,
assume $q\in\mathbb Q\cap\hsbrackets{2^{-1}-\hsparen{8n}^{-1}\theta,2^{-1}-\hsparen{32n}^{-1}\theta}$,
for every $k\in\hsset{0,1,\ldots,n}$ let $\mathfrak p_k=2-n^{-1}\theta k$,
assume that $X$ is integrable,
assume $\LpNorm{X-\E\hsbrackets{X}}_{L^{\mathfrak p_{j-1}}\hsparen{\Prob;\R^d}}\le M$,
let $\mathbf H\in C\hsparen{\R^d,\R^{\mathfrak d}}$ satisfy $\lipconstant\hsparen{\mathbf H}\le K$,
assume for all $w\in\R^d$ that
\begin{equation}\llabel{eq:unbiased}
 \E\hsbrackets{\mathcal H\hsparen{w,\cdot}}=\mathbf H\hsparen{w}
 \qquad\text{and}\qquad
 \LpNorm{\mathcal H\hsparen{w,\cdot}}_{L^2\hsparen{\Prob;\R^{\mathfrak d}}}\le\mathscr A,
\end{equation}
and let $B\in\hsparen{0,\infty}$ satisfy
\begin{equation}\llabel{normalization}
 B=6\hsparen{KM+\mathscr A}
 \hsparen[\bigg]{\frac{\hsparen{1-q}^{1-\mathfrak p_j}}
 {1-2^{\mathfrak p_j/\mathfrak p_{j-1}-\mathfrak p_j}q^{1-\mathfrak p_j}}}^{1/\mathfrak p_j}
 \qquad\text{and}\qquad
 \mathcal R=\hsceil[\bigg]{\hsparen[\bigg]{\frac{2B}{\mathscr A}}^{\mathfrak p_j/\hsparen{\mathfrak p_j-1}}}\ifnocf.
\end{equation}
\cfload[.]
Then
\begin{enumerate}[label=(\roman*)]
\item\llabel{output} it holds that $\E\hsbrackets{Y}=\mathbf H\hsparen{\E\hsbrackets{X}}$,
\item\llabel{moment} it holds that $\LpNorm{Y}_{L^{\mathfrak p_j}\hsparen{\Prob;\R^{\mathfrak d}}}\le2\mathscr A$, and
\item\llabel{calls} it holds that
$\E\hsbrackets{\mathcal M}\le\hsparen{10^6\theta^{-1}}^{4/\hsparen{1-\theta}}
 n^{\mathfrak p_n/\hsparen{\mathfrak p_n-1}}
 \hsparen{1+KM/\mathscr A}^{\mathfrak p_n/\hsparen{\mathfrak p_n-1}}$.
\end{enumerate}
\cfout
\end{athm}
\begin{aproof}
Throughout this proof for every $i\in\hsset{1,2,\ldots,\mathcal R}$ let
$T_i\colon\Omega\to\R^{\mathfrak d}$ satisfy
\begin{equation}\llabel{weighted-increment}
 T_i=\frac{\Delta_{\mathcal J_i,i}}{\hsparen{1-q}q^{\mathcal J_i}}\ifnocf.
\end{equation}
\cfload[.]
\startnewargseq
\argument{the assumption that for all $k\in\hsset{0,1,\ldots,n}$ it holds that $\mathfrak p_k=2-n^{-1}\theta k$;
 the assumption that $\theta\in\hsparen{0,1}$ and $j\in\hsset{1,2,\ldots,n}$;
}{that
\begin{equation}\llabel{exponents}
 1<2-\theta=\mathfrak p_n\le \mathfrak p_j=\mathfrak p_{j-1}-\frac{\theta}{n}<\mathfrak p_{j-1}\le2\dott
\end{equation}}
\argument{\cref{set:sample:single-term.empirical-mean}; \lref{exponents}; \cref{lem:sample:mean} (applied for every $i\in\hsset{1,2,\ldots,\mathcal R}$, $\ell\in\N_0$, $b\in\hsset{0,1}$ with $p\curvearrowleft \mathfrak p_{j-1}$, $m\curvearrowleft 2^\ell$, $\mathcal E\curvearrowleft \R^d$,
 $\hsparen{\mathcal Z_k}_{k\in\hsset{1,2,\ldots,m}}\curvearrowleft \hsparen{\mathcal Z_{\ell,k,b,i}-\E\hsbrackets{X}}_{k\in\hsset{1,2,\ldots,2^\ell}}$
 in the notation of \cref{lem:sample:mean});
 the assumption that $\LpNorm{X-\E\hsbrackets{X}}_{L^{\mathfrak p_{j-1}}\hsparen{\Prob;\R^d}}\le M$;
 the assumption that for all $i\in\hsset{1,2,\ldots,\mathcal R}$, $\ell\in\N_0$, $b\in\hsset{0,1}$ it holds that
 $\mathcal Z_{\ell,k,b,i}$, $k\in\hsset{1,2,\ldots,2^\ell}$, are \iid;
 the assumption that for all $i\in\hsset{1,2,\ldots,\mathcal R}$, $\ell\in\N_0$, $b\in\hsset{0,1}$ it holds that
 $\hsparen{\mathcal Z_{\ell,1,b,i}}_*\hsparen{\Prob}=X_*\hsparen{\Prob}$;
}{that for all $i\in\hsset{1,2,\ldots,\mathcal R}$, $\ell\in\N_0$, $b\in\hsset{0,1}$ it holds that
\begin{equation}\llabel{centered-mean}
 \LpNorm{Z_{\ell,b,i}-\E\hsbrackets{X}}_{L^{\mathfrak p_{j-1}}\hsparen{\Prob;\R^d}}
 =\LpNorm[\bigg]{2^{-\ell}\sum_{k=1}^{2^\ell}\hsparen{\mathcal Z_{\ell,k,b,i}-\E\hsbrackets{X}}}_{L^{\mathfrak p_{j-1}}\hsparen{\Prob;\R^d}}
 \le2M2^{\ell/\mathfrak p_{j-1}-\ell}\dott
\end{equation}}
\argument{\cref{set:sample:single-term.observer-law}; \cref{set:sample:single-term.empirical-mean}; \cref{set:sample:single-term.level-values};
 the assumption that for all $i\in\hsset{1,2,\ldots,\mathcal R}$, $\ell\in\N_0$, $b\in\hsset{0,1}$ it holds that
 $\mathcal Z_{\ell,k,b,i}$, $k\in\hsset{1,2,\ldots,2^\ell}$, are \iid;
 the assumption that for all $i\in\hsset{1,2,\ldots,\mathcal R}$, $\ell\in\N_0$, $b\in\hsset{0,1}$ it holds that
 $\hsparen{\mathcal Z_{\ell,1,b,i}}_*\hsparen{\Prob}=X_*\hsparen{\Prob}$;
 the assumption that for all $i\in\hsset{1,2,\ldots,\mathcal R}$, $\ell\in\N_0$, $b\in\hsset{0,1}$,
 $k\in\hsset{1,2,\ldots,2^\ell}$ it holds that $\mathsf H_{\ell,k,b,i}$ is
 $\hsparen{\mathcal B\hsparen{\R^d}\otimes\mathcal G_{\ell,b,i}}/\mathcal B\hsparen{\R^{\mathfrak d}}$-measurable;
 the assumption that for all $i\in\hsset{1,2,\ldots,\mathcal R}$, $\ell\in\N_0$, $b\in\hsset{0,1}$ it holds that
 $\sigma\hsparen{\mathcal Z_{\ell,k,b,i}\colon k\in\hsset{1,2,\ldots,2^\ell}}$ and $\mathcal G_{\ell,b,i}$ are independent;
 the assumption that for all $i\in\hsset{1,2,\ldots,\mathcal R}$, $\ell\in\N_0$, $b\in\hsset{0,1}$,
 $w\in\R^d$ it holds that
 $\mathsf H_{\ell,k,b,i}\hsparen{w}$, $k\in\hsset{1,2,\ldots,2^\ell}$, are \iid;
 Fubini's theorem;
}{that for every $i\in\hsset{1,2,\ldots,\mathcal R}$, $\ell\in\N_0$ and every measurable
$f\colon\R^d\times\R^{\mathfrak d}\to\hsbrackets{0,\infty}$ it holds that
\begin{equation}\llabel{level-law}
 \begin{aligned}
 \E\hsbrackets{f\hsparen{Z_{\ell,0,i},P_{\ell,i}}}
 =\E\hsbrackets{f\hsparen{Z_{\ell,1,i},Q_{\ell,i}}}=\int_{\R^d}\E\hsbrackets[\bigg]{f\hsparen[\bigg]{w,2^{-\ell}\sum_{k=1}^{2^\ell}
 \mathsf H_{\ell,k,0,1}\hsparen{w}}}\hsparen{Z_{\ell,0,1}}_*\hsparen{\Prob}\hsparen{\dd w}\dott
 \end{aligned}
\end{equation}}
\argument{\cref{set:sample:single-term.observer-law}; \lref{eq:unbiased}; \lref{level-law};
 the assumption that for all $\ell\in\N_0$, $w\in\R^d$ it holds that
 $\mathsf H_{\ell,k,0,1}\hsparen{w}$, $k\in\hsset{1,2,\ldots,2^\ell}$, are \iid;
}{that for all $i\in\hsset{1,2,\ldots,\mathcal R}$, $\ell\in\N_0$ it holds that
\begin{equation}\llabel{variance}
 \begin{aligned}
 \LpNorm{P_{\ell,i}-\mathbf H\circ Z_{\ell,0,i}}_{L^2\hsparen{\Prob;\R^{\mathfrak d}}}^2
 &=2^{-\ell}\int_{\R^d}
 \hsparen[\big]{\E\hsbrackets{\hsabs{\mathcal H\hsparen{w}}^2}-\hsabs{\mathbf H\hsparen{w}}^2}
 \hsparen{Z_{\ell,0,1}}_*\hsparen{\Prob}\hsparen{\dd w}
 \\
 &\le 2^{-\ell}\mathscr A^2\dott
 \end{aligned}
\end{equation}}
\argument{\lref{exponents}; \lref{centered-mean}; \lref{variance};
 the assumption that $\lipconstant\hsparen{\mathbf H}\le K$; Jensen's inequality; the triangle inequality;
}{that for all $i\in\hsset{1,2,\ldots,\mathcal R}$, $\ell\in\N_0$ it holds that
\begin{equation}\llabel{level-error}
 \begin{aligned}
 \LpNorm{P_{\ell,i}-\mathbf H\hsparen{\E\hsbrackets{X}}}_{L^{\mathfrak p_j}\hsparen{\Prob;\R^{\mathfrak d}}}
 &\le\LpNorm{P_{\ell,i}-\mathbf H\circ Z_{\ell,0,i}}_{L^2\hsparen{\Prob;\R^{\mathfrak d}}}
 +K\LpNorm{Z_{\ell,0,i}-\E\hsbrackets{X}}_{L^{\mathfrak p_{j-1}}\hsparen{\Prob;\R^d}}\\
 &\le\mathscr A2^{-\ell/2}+2KM2^{\ell/\mathfrak p_{j-1}-\ell}
 \le\hsparen{2KM+\mathscr A}2^{\ell/\mathfrak p_{j-1}-\ell}\dott
 \end{aligned}
\end{equation}}
\argument{\cref{set:sample:single-term.increment-definition}; \lref{eq:unbiased};
 \lref{exponents}; \lref{level-law}; \lref{level-error}; Jensen's inequality; the triangle inequality;
}{that for all $i\in\hsset{1,2,\ldots,\mathcal R}$, $\ell\in\N_0$ it holds that
\begin{equation}\llabel{increments}
 \begin{aligned}
 \LpNorm{\Delta_{\ell,i}}_{L^{\mathfrak p_j}\hsparen{\Prob;\R^{\mathfrak d}}}
 &\le\mathscr A\mathbf1_{\hsset{0}}\hsparen{\ell}
 +\hsparen{2KM+\mathscr A}\hsparen{1+2^{1-1/\mathfrak p_{j-1}}}2^{\ell/\mathfrak p_{j-1}-\ell}\mathbf1_{\N}\hsparen{\ell}\\
 &\le6\hsparen{KM+\mathscr A}2^{\ell/\mathfrak p_{j-1}-\ell}\dott
 \end{aligned}
\end{equation}}
\argument{the assumption that for all $i\in\hsset{1,2,\ldots,\mathcal R}$, $\ell\in\N_0$ it holds that
 $\Prob\hsparen{\mathcal J_i=\ell}=\hsparen{1-q}q^\ell$; \cref{set:sample:single-term.data-sigma-algebra};
 \cref{set:sample:single-term.increment-definition}; \lref{weighted-increment}; \lref{level-law};
 the fact that for all $i\in\hsset{1,2,\ldots,\mathcal R}$, $\ell\in\N_0$ it holds that
 $\Delta_{\ell,i}$ is $\mathcal A_i$-measurable;
 the assumption that for all $i\in\hsset{1,2,\ldots,\mathcal R}$, $\ell\in\N$ it holds that
 $Q_{\ell-1,i}$ and $P_{\ell,i}$ are independent;
 the assumption that $\mathcal A_1,\mathcal A_2,\ldots,\mathcal A_{\mathcal R},
 \sigma\hsparen{\mathcal J_1},\sigma\hsparen{\mathcal J_2},\ldots,\sigma\hsparen{\mathcal J_{\mathcal R}}$ are independent;
}{that for all $F_1,F_2,\ldots,F_{\mathcal R}\in\mathcal B\hsparen{\R^{\mathfrak d}}$ it holds that
\begin{equation}\llabel{replica-law}
 \begin{aligned}
 \Prob\hsparen[\Bigg]{\bigcap_{i=1}^{\mathcal R}\hsset{T_i\in F_i}}
 &=\prod_{i=1}^{\mathcal R}\hsbrackets[\Bigg]{\sum_{\ell=0}^\infty\hsparen{1-q}q^\ell
 \Prob\hsparen[\bigg]{\frac{\Delta_{\ell,1}}{\hsparen{1-q}q^\ell}\in F_i}}
 =\prod_{i=1}^{\mathcal R}\Prob\hsparen{T_1\in F_i}\dott
 \end{aligned}
\end{equation}}
\argument{\lref{exponents};
 the assumption that $q\in\hsbrackets{2^{-1}-\hsparen{8n}^{-1}\theta,2^{-1}-\hsparen{32n}^{-1}\theta}$;
 the fact that for all $v\in\hsclosedopen{0,1}$ it holds that $-\ln\hsparen{1-v}\le v/\hsparen{1-v}$;
}{that
\begin{equation}\llabel{gap}
 \begin{aligned}
 -\frac{\ln\hsparen{2^{\mathfrak p_j/\mathfrak p_{j-1}-\mathfrak p_j}q^{1-\mathfrak p_j}}}{\ln2}
 &=\frac{\theta}{n\mathfrak p_{j-1}}+\frac{\hsparen{\mathfrak p_j-1}\ln\hsparen{2q}}{\ln2}\\
 &\ge\frac{\theta}{2n}-\frac{\hsparen{1-n^{-1}\theta}\theta}{\hsparen{4n-\theta}\ln2}
 \ge\frac{\theta}{2n}-\frac{\theta}{4n\ln2}
 \ge\frac{\theta}{8n}>0\dott
 \end{aligned}
\end{equation}}
\argument{\lref{normalization}; \lref{increments}; \lref{replica-law}; \lref{gap}; Tonelli's theorem;
}{that
\begin{equation}\llabel{single-moment}
 \begin{aligned}
 \LpNorm{T_1}_{L^{\mathfrak p_j}\hsparen{\Prob;\R^{\mathfrak d}}}^{\mathfrak p_j}
 &=\sum_{\ell=0}^\infty\hsbrackets{\hsparen{1-q}q^\ell}^{1-\mathfrak p_j}
 \LpNorm{\Delta_{\ell,1}}_{L^{\mathfrak p_j}\hsparen{\Prob;\R^{\mathfrak d}}}^{\mathfrak p_j}\\
 &\le\hsbrackets{6\hsparen{KM+\mathscr A}}^{\mathfrak p_j}\hsparen{1-q}^{1-\mathfrak p_j}\sum_{\ell=0}^\infty\hsparen{2^{\mathfrak p_j/\mathfrak p_{j-1}-\mathfrak p_j}q^{1-\mathfrak p_j}}^\ell=B^{\mathfrak p_j}\dott
 \end{aligned}
\end{equation}}
\argument{\cref{set:sample:single-term.increment-definition}; \cref{set:sample:single-term.average-output}; \lref{weighted-increment};
 \lref{level-law}; \lref{level-error}; \lref{replica-law}; \lref{single-moment}; Fubini's theorem;
}{that
\begin{equation}\llabel{telescope}
 \E\hsbrackets{Y}=\E\hsbrackets{T_1}
 =\sum_{\ell=0}^\infty\E\hsbrackets{\Delta_{\ell,1}}
 =\lim_{m\to\infty}\E\hsbrackets{P_{m,1}}=\mathbf H\hsparen{\E\hsbrackets{X}}\dott
\end{equation}}
\argument{\lref{telescope};}{\lref{output}\dott}
\startnewargseq
\argument{\cref{set:sample:single-term.average-output}; \lref{eq:unbiased}; \lref{normalization};
 \lref{weighted-increment}; \lref{exponents}; \lref{replica-law}; \lref{single-moment}; \lref{telescope};
 \cref{lem:sample:mean} (applied with $p\curvearrowleft \mathfrak p_j$, $m\curvearrowleft \mathcal R$, $\mathcal E\curvearrowleft \R^{\mathfrak d}$,
 $\hsparen{\mathcal Z_i}_{i\in\hsset{1,2,\ldots,m}}\curvearrowleft \hsparen{T_i}_{i\in\hsset{1,2,\ldots,\mathcal R}}$
 in the notation of \cref{lem:sample:mean}); Jensen's inequality; the triangle inequality;
}{that
\begin{equation}\llabel{average-moment}
 \begin{split}
 \LpNorm{Y}_{L^{\mathfrak p_j}\hsparen{\Prob;\R^{\mathfrak d}}}
 &=\LpNorm[\bigg]{\frac{1}{\mathcal R}\sum_{i=1}^{\mathcal R}T_i}_{L^{\mathfrak p_j}\hsparen{\Prob;\R^{\mathfrak d}}}\le\hsabs{\E\hsbrackets{T_1}}
 +\LpNorm[\bigg]{\frac{1}{\mathcal R}\sum_{i=1}^{\mathcal R}\hsparen{T_i-\E\hsbrackets{T_1}}}_{L^{\mathfrak p_j}\hsparen{\Prob;\R^{\mathfrak d}}}\\
 &\le\hsabs{\mathbf H\hsparen{\E\hsbrackets{X}}}
 +2\LpNorm{T_1}_{L^{\mathfrak p_j}\hsparen{\Prob;\R^{\mathfrak d}}}\mathcal R^{1/\mathfrak p_j-1}\le\mathscr A+2B\mathcal R^{1/\mathfrak p_j-1}\\
 &\le\mathscr A+2B\hsbrackets[\bigg]{\hsparen[\bigg]{\frac{2B}{\mathscr A}}^{\mathfrak p_j/\hsparen{\mathfrak p_j-1}}}^{1/\mathfrak p_j-1}
 =\mathscr A+2B\frac{\mathscr A}{2B}=2\mathscr A\dott
 \end{split}
\end{equation}}
\argument{\lref{average-moment};}{\lref{moment}\dott}
\startnewargseq
\argument{\lref{exponents}; \lref{gap};
 the assumption that $q\le2^{-1}-\hsparen{32n}^{-1}\theta$;
 the fact that for all $u\in\hsparen{0,\infty}$ it holds that $\hsparen{1-e^{-u}}^{-1}\le1+u^{-1}$;
}{that
\begin{equation}\llabel{geometric-factor}
 \frac{\hsparen{1-q}^{1-\mathfrak p_j}}{1-2^{\mathfrak p_j/\mathfrak p_{j-1}-\mathfrak p_j}q^{1-\mathfrak p_j}}
 \le\frac{2}{1-2^{-\theta/\hsparen{8n}}}
 \le2\hsparen[\bigg]{1+\frac{8n}{\theta\ln2}}\le\frac{32n}{\theta}\dott
\end{equation}}
\argument{\lref{normalization}; \lref{geometric-factor};
 the fact that for all $u\in\hsclosedopen{1,\infty}$ it holds that $\hsceil{u}\le2u$;
}{that
\begin{equation}\llabel{replications}
 \mathcal R\le2\hsbrackets[\bigg]{12\hsparen[\bigg]{1+\frac{KM}{\mathscr A}}}^{\mathfrak p_j/\hsparen{\mathfrak p_j-1}}
 \hsparen[\bigg]{\frac{32n}{\theta}}^{1/\hsparen{\mathfrak p_j-1}}\dott
\end{equation}}
\argument{the assumption that for all $i\in\hsset{1,2,\ldots,\mathcal R}$, $\ell\in\N_0$ it holds that
 $\Prob\hsparen{\mathcal J_i=\ell}=\hsparen{1-q}q^\ell$; \cref{set:sample:single-term.average-output};
 the assumption that $q\le2^{-1}-\hsparen{32n}^{-1}\theta$; Tonelli's theorem;
}{that
\begin{equation}\llabel{expected-count}
 \E\hsbrackets{\mathcal M}
 =\mathcal R\hsparen{1-q}\hsparen[\bigg]{\sum_{\ell=0}^\infty\hsparen{2q}^\ell
 +q\sum_{\ell=0}^\infty\hsparen{2q}^\ell}
 =\frac{\mathcal R\hsparen{1-q^2}}{1-2q}\le\frac{16n}{\theta}\mathcal R\dott
\end{equation}}
\argument{\lref{exponents}; \lref{replications}; \lref{expected-count};
 the fact that $\mathfrak p_j/\hsparen{\mathfrak p_j-1}\le\mathfrak p_n/\hsparen{\mathfrak p_n-1}
 \le4/\hsparen{1-\theta}$;
}{that
\begin{equation}\llabel{count-bound}
 \E\hsbrackets{\mathcal M}
 \le\hsbrackets[\bigg]{\frac{384n}{\theta}\hsparen[\bigg]{1+\frac{KM}{\mathscr A}}}^{\mathfrak p_j/\hsparen{\mathfrak p_j-1}}
 \le\hsparen{10^6\theta^{-1}}^{4/\hsparen{1-\theta}}
 \hsbrackets[\bigg]{n\hsparen[\bigg]{1+\frac{KM}{\mathscr A}}}^{\mathfrak p_n/\hsparen{\mathfrak p_n-1}}\dott
\end{equation}}
\argument{\lref{count-bound};}{\lref{calls}\dott}
\end{aproof}

\subsection{Nested randomized sums}
\label{sec:sample:sum}

\begin{athm}{lemma}{lem:sample:geometric-sum}
Let $\hsparen{\Omega,\mathcal S,\Prob}$ be a probability space, let
$\hsparen{\mathcal E,\hsinner{\cdot,\cdot}_{\mathcal E},\hsnorm{\cdot}_{\mathcal E}}$ be a separable $\R$-Hilbert space,
let $b,M\in\hsclosedopen{0,\infty}$, $p\in\hsparen{1,\infty}$, $q\in\hsparen{0,1}$, $\nu\in\hsparen{0,\infty}$
satisfy $q2^\nu<1$ and $q^{1-p}2^{-p\nu}<1$,
for every $\ell\in\N_0$ let $V_\ell\colon\Omega\to\mathcal E$ be a \RV,
assume $\LpNorm{V_0}_{L^p\hsparen{\Prob;\mathcal E}}\le b$,
assume for all $\ell\in\N$ that
\begin{equation}\llabel{eq:positivebound}
 \LpNorm{V_\ell}_{L^p\hsparen{\Prob;\mathcal E}}\le M2^{-\nu\ell},
\end{equation}
let $\mathcal J\colon\Omega\to\N_0$ be a \RV\ with $\forall\,k\in\N_0\colon\Prob\hsparen{\mathcal J=k}=\hsparen{1-q}q^k$,
and assume that $\mathcal J$ and $\hsparen{V_0,V_1,\ldots}$ are independent \cfload.
Then
\begin{equation}\llabel{eq:sample:geometric-sum}
 \textstyle\LpNorm[\big]{\sum_{\ell=0}^{\mathcal J}q^{-\ell}V_\ell}_{L^p\hsparen{\Prob;\mathcal E}}
 \le\max\hsset[\Big]{b,\frac{M}{1-q2^\nu}}
 \hsparen[\Big]{\frac{1-q}{1-q^{1-p}2^{-p\nu}}}^{1/p}\ifnocf.
\end{equation}
\cfout[.]
\end{athm}
\begin{aproof}
\argument{\lref{eq:positivebound};
 the assumption that $\LpNorm{V_0}_{L^p\hsparen{\Prob;\mathcal E}}\le b$;
 the assumption that $q2^\nu<1$; Minkowski's inequality;
}{that for all $k\in\N_0$ it holds that
\begin{equation}\llabel{eq:finite-bound}
 \begin{split}
 &\textstyle\LpNorm[\big]{\sum_{\ell=0}^kq^{-\ell}V_\ell}_{L^p\hsparen{\Prob;\mathcal E}}
 \le\LpNorm{V_0}_{L^p\hsparen{\Prob;\mathcal E}}
 +\sum_{\ell=1}^kq^{-\ell}\LpNorm{V_\ell}_{L^p\hsparen{\Prob;\mathcal E}}\\
 &\textstyle\qquad\le b+M\sum_{\ell=1}^k\hsparen{q2^\nu}^{-\ell}
 =b+\frac{M}{1-q2^\nu}\hsbrackets[\big]{\hsparen{q2^\nu}^{-k}-1}\le\max\hsset[\Big]{b,\frac{M}{1-q2^\nu}}\hsparen{q2^\nu}^{-k}\dott
 \end{split}
\end{equation}}
\argument{the assumption that $\mathcal J$ and $\hsparen{V_0,V_1,\ldots}$ are independent;
 the assumption that for all $k\in\N_0$ it holds that $\Prob\hsparen{\mathcal J=k}=\hsparen{1-q}q^k$;
 Tonelli's theorem;
}{that
\begin{equation}\llabel{stopped-moment}
 \begin{split}
 &\textstyle\LpNorm[\big]{\sum_{\ell=0}^{\mathcal J}q^{-\ell}V_\ell}_{L^p\hsparen{\Prob;\mathcal E}}^p
 =\sum_{k=0}^\infty\E\hsbrackets[\Big]{\mathbf1_{\hsset{k}}\hsparen{\mathcal J}
 \hsnorm[\big]{\sum_{\ell=0}^kq^{-\ell}V_\ell}_{\mathcal E}^p}\\
 &\textstyle\qquad=\sum_{k=0}^\infty\Prob\hsparen{\mathcal J=k}
 \E\hsbrackets[\Big]{\hsnorm[\big]{\sum_{\ell=0}^kq^{-\ell}V_\ell}_{\mathcal E}^p}=\hsparen{1-q}\sum_{k=0}^\infty q^k
 \LpNorm[\big]{\sum_{\ell=0}^kq^{-\ell}V_\ell}_{L^p\hsparen{\Prob;\mathcal E}}^p\dott
 \end{split}
\end{equation}}
\argument{\lref{eq:finite-bound}; \lref{stopped-moment};
 the assumption that $q^{1-p}2^{-p\nu}<1$;
}{\lref{eq:sample:geometric-sum}\dott}
\end{aproof}

\begin{athm}{lemma}{lem:sample:sum}
Assume \cref{set:sample:antithetic}, let $\theta\in\hsparen{0,1}$, $n\in\N$,
$j\in\hsset{1,2,\ldots,n}$, $A,K,M\in\hsclosedopen{0,\infty}$, $r,p,\delta\in\R$ satisfy
\begin{equation}\llabel{eq:nested-parameters}
 \textstyle r=2-\frac{\theta\hsparen{j-1}}{n},\qquad
 p=2-\frac{\theta j}{n},
 \qquad\text{and}\qquad \delta=p-\frac{p}{r}+\frac{\hsparen{p-1}\ln q}{\ln2},
\end{equation}
assume $q\in\hsbrackets{2^{-1}-\hsparen{16n}^{-1}\theta,2^{-1}-\hsparen{32n}^{-1}\theta}$,
let $\mathbf{H}\in C\hsparen{\R^d,\R^{\mathfrak d}}$ satisfy for all $v,w\in\R^d$, $z\in\Xi$ that
\begin{equation}\llabel{function-bounds}
 \hsabs{\mathbf{H}\hsparen{v}}\le A,\qquad
 \hsabs{\mathbf{H}\hsparen{v}-\mathbf{H}\hsparen{w}}\le K\hsabs{v-w},
 \qquad\text{and}\qquad
 \mathcal H\hsparen{w,z}=\mathbf{H}\hsparen{w},
\end{equation}
assume that $X$ is integrable,
assume $\LpNorm{X-\E\hsbrackets{X}}_{L^r\hsparen{\Prob;\R^d}}\le M$,
let $\mathsf S_i\colon\Omega\to\R^{\mathfrak d}$, $i\in\N$, be \iid\ \RVs\ with
\begin{equation}\llabel{nested-sum}
 \mathsf S_1=\mathbf{H}\hsparen{\mathcal Z_{1,1}}
 +\sum_{\ell=1}^{\mathcal J_1}q^{-\ell}\Delta_{\ell,1},
\end{equation}
let $\mathfrak b\in\R$, $\mathfrak R\in\N$ satisfy
\begin{equation}\llabel{eq:sample:sum-normalization}
 \textstyle\mathfrak b=\frac{2^{1-1/r} KM}{1-q2^{1-1/r}}\hsparen[\Big]{\frac{1-q}{1-2^{-\delta}}}^{1/p}
 \qquad\text{and}\qquad
 \mathfrak R=\max\hsset[\bigg]{1,\hsceil[\Big]{\hsparen[\Big]{\frac{2\mathfrak b}{\max\hsset{1,A}}}^{p/\hsparen{p-1}}}},
\end{equation}
and let $Y\colon\Omega\to\R^{\mathfrak d}$ satisfy $Y=\mathfrak R^{-1}\sum_{i=1}^{\mathfrak R}\mathsf S_i$ \cfload.
Then
\begin{enumerate}[label=(\roman*)]
\item\llabel{averages} it holds for all $m\in\N$ that
$\LpNorm{\mathbf{H}\hsparen{\E\hsbrackets{X}}-m^{-1}\sum_{i=1}^m\mathsf S_i}_{L^p\hsparen{\Prob;\R^{\mathfrak d}}}
\le\mathfrak b\min\hsset{1,2m^{1/p-1}}$,
\item\llabel{output} it holds that $\E\hsbrackets{Y}=\mathbf{H}\hsparen{\E\hsbrackets{X}}$ and $\LpNorm{Y}_{L^p\hsparen{\Prob;\R^{\mathfrak d}}}\le2\max\hsset{1,A}$, and
\item\llabel{replication} it holds that
$\mathfrak R\le1+\hsparen{\frac{10KM}{\max\hsset{1,A}}}^{p/\hsparen{p-1}}
\hsparen{\frac{16n}{\theta}}^{1/\hsparen{p-1}}
\le\hsparen{\frac{10^6}{\theta}}^{4/\hsparen{1-\theta}}
n^{1/\hsparen{1-\theta}}\hsparen{1+\frac{KM}{\max\hsset{1,A}}}^{\hsparen{2-\theta}/\hsparen{1-\theta}}$.
\end{enumerate}
\cfout
\end{athm}
\begin{aproof}
Throughout this proof for every $m\in\N$, $i\in\hsset{1,2,\ldots,m}$ let
$W_{m,i}\colon\Omega\to\R^d$ satisfy
\begin{equation}\llabel{sample-difference}
 W_{m,i}=\mathcal Z_{1,i}-\mathcal Z_{1,m+i}\ifnocf.
\end{equation}
\cfload[.]
\startnewargseq
\argument{\lref{eq:nested-parameters};
 the assumption that $j\in\hsset{1,2,\ldots,n}$;
 the assumption that $\theta\in\hsparen{0,1}$;
 the assumption that $2^{-1}-\hsparen{16n}^{-1}\theta\le q\le2^{-1}-\hsparen{32n}^{-1}\theta$;
}{that
\begin{equation}\llabel{exponent-relations}
 1<2-\theta\le p<r\le2,\qquad q2^{1-1/r}<2^{-1/2},
 \qquad\text{and}\qquad q^{1-p}2^{p/r-p}=2^{-\delta}\dott
\end{equation}}
\argument{\lref{eq:nested-parameters}; \lref{exponent-relations};
 the assumption that $q\ge2^{-1}-\hsparen{16n}^{-1}\theta$;
 the fact that for all $x\in\hsbrackets{0,1/2}$ it holds that $\ln\hsparen{1-x}\ge-2x\ln2$;
}{that
\begin{equation}\llabel{gap-estimate}
 \textstyle\delta=\frac{r-p}{r}+\hsparen{p-1}\frac{\ln\hsparen{2q}}{\ln2}
 \ge\frac{\theta}{2n}-2\hsparen{p-1}\hsparen{1-2q}
 \ge\frac{\theta}{2n}-\frac{\theta}{4n}=\frac{\theta}{4n}>0\dott
\end{equation}}
\argument{\lref{sample-difference};
 the assumption that $\mathcal Z_{1,i}$, $i\in\N$, are \iid;
}{that for all $m\in\N$, $a_1,a_2,\ldots,a_m\in\hsset{-1,1}$ it holds that
\begin{equation}\llabel{signed-pair-law}
 \hsparen{W_{m,1},W_{m,2},\ldots,W_{m,m}}_*\hsparen{\Prob}
 =\hsparen{a_1W_{m,1},a_2W_{m,2},\ldots,a_mW_{m,m}}_*\hsparen{\Prob}\dott
\end{equation}}
\argument{\lref{sample-difference}; \lref{exponent-relations}; \lref{signed-pair-law};
 the assumption that $\mathcal Z_{1,i}$, $i\in\N$, are \iid;
 the assumption that $\hsparen{\mathcal Z_{1,1}}_*\hsparen{\Prob}=X_*\hsparen{\Prob}$;
 the assumption that $\LpNorm{X-\E\hsbrackets{X}}_{L^r\hsparen{\Prob;\R^d}}\le M$;
 the fact that for all $m\in\N$, $v_1,v_2,\ldots,v_m\in\R^d$ it holds that
 \begin{equation}\llabel{sign-average}
  \textstyle2^{-m}\sum_{a_1,a_2,\ldots,a_m\in\hsset{-1,1}}\hsabs[\big]{\sum_{i=1}^m a_i v_i}^2
  =\sum_{i=1}^m\hsabs{v_i}^2;
 \end{equation}
 the fact that for all $m\in\N$, $v_1,v_2,\ldots,v_m\in\R^d$ it holds that
 $\hsparen{\sum_{i=1}^m\hsabs{v_i}^2}^{r/2}\le\sum_{i=1}^m\hsabs{v_i}^r$;
 Jensen's inequality; the triangle inequality;
}{that for all $m\in\N$ it holds that
\begin{equation}\llabel{paired-samples}
 \begin{split}
 \textstyle\E\hsbrackets[\Big]{\hsabs[\big]{\sum_{i=1}^m W_{m,i}}^r}
 &\textstyle=2^{-m}\sum_{a_1,a_2,\ldots,a_m\in\hsset{-1,1}}
 \E\hsbrackets[\Big]{\hsabs[\big]{\sum_{i=1}^m a_i W_{m,i}}^r}\\
 &\textstyle\le\E\hsbrackets[\Big]{\hsparen[\big]{\sum_{i=1}^m\hsabs{W_{m,i}}^2}^{r/2}}
 \le\sum_{i=1}^m\E\hsbrackets[\big]{\hsabs{W_{m,i}}^r}\le m\hsparen{2M}^r\dott
 \end{split}
\end{equation}}
\argument{\cref{set:sample:antithetic.half-means}; \lref{eq:nested-parameters};
 \lref{sample-difference}; \lref{paired-samples};
}{that for all $\ell\in\N$ it holds that
\begin{equation}\llabel{eq:paired-halves}
 \textstyle\LpNorm{u_{\ell,1}-v_{\ell,1}}_{L^r\hsparen{\Prob;\R^d}}
 =2^{1-\ell}\LpNorm[\big]{\sum_{i=1}^{2^{\ell-1}}W_{2^{\ell-1},i}}_{L^r\hsparen{\Prob;\R^d}}
 \le2M\,2^{\hsparen{1/r-1}\hsparen{\ell-1}}\dott
\end{equation}}
\argument{\cref{set:sample:antithetic.positive-increment}; \lref{function-bounds};
 \lref{eq:paired-halves};
 the triangle inequality;
}{that for all $\ell\in\N$ it holds that
\begin{equation}\llabel{eq:sample:sum-increment-bound}
 \begin{split}
 \LpNorm{\Delta_{\ell,1}}_{L^r\hsparen{\Prob;\R^{\mathfrak d}}}
 &\textstyle\le\frac K4\hsbrackets{\LpNorm{v_{\ell,1}-u_{\ell,1}}_{L^r\hsparen{\Prob;\R^d}}
 +\LpNorm{u_{\ell,1}-v_{\ell,1}}_{L^r\hsparen{\Prob;\R^d}}}\\
 &\textstyle=\frac K2\LpNorm{u_{\ell,1}-v_{\ell,1}}_{L^r\hsparen{\Prob;\R^d}}
 \le 2^{1-1/r} KM 2^{\ell/r-\ell}\dott
 \end{split}
\end{equation}}
\argument{\cref{set:sample:antithetic.half-means};
 the assumption that $\mathcal Z_{1,i}$, $i\in\N$, are \iid;
}{that \llabel{half-mean-laws}for all $\ell\in\N$ it holds that
$u_{\ell+1,1}=\frac{u_{\ell,1}+v_{\ell,1}}{2}$ and
$\hsparen{u_{\ell,1}}_*\hsparen{\Prob}=\hsparen{v_{\ell,1}}_*\hsparen{\Prob}$\dott}
\argument{\cref{set:sample:antithetic.positive-increment}; \lref{function-bounds}; \lref{half-mean-laws};
}{that for all $\ell\in\N$ it holds that
\begin{equation}\llabel{eq:increment-expectation}
 \begin{split}
 \textstyle\E\hsbrackets{\Delta_{\ell,1}}
 \textstyle=\E\hsbrackets[\Big]{\mathbf{H}\hsparen[\big]{\frac{u_{\ell,1}+v_{\ell,1}}{2}}}
 -\frac{\E\hsbrackets{\mathbf{H}\hsparen{u_{\ell,1}}}+\E\hsbrackets{\mathbf{H}\hsparen{v_{\ell,1}}}}{2}
 \textstyle=\E\hsbrackets{\mathbf{H}\hsparen{u_{\ell+1,1}}}-\E\hsbrackets{\mathbf{H}\hsparen{u_{\ell,1}}}\dott
 \end{split}
\end{equation}}
\argument{\cref{set:sample:antithetic.half-means}; \lref{eq:nested-parameters};
 \lref{function-bounds}; \lref{exponent-relations};
 the assumption that $\mathcal Z_{1,i}$, $i\in\N$, are \iid;
 the assumption that $\hsparen{\mathcal Z_{1,1}}_*\hsparen{\Prob}=X_*\hsparen{\Prob}$;
 the assumption that $\LpNorm{X-\E\hsbrackets{X}}_{L^r\hsparen{\Prob;\R^d}}\le M$;
 \cref{lem:sample:mean} (applied for every $k\in\N_0$ with $p\curvearrowleft r$, $m\curvearrowleft2^k$, $\mathcal E\curvearrowleft\R^d$,
 $\hsparen{\mathcal Z_i}_{i\in\hsset{1,2,\ldots,m}}
 \curvearrowleft\hsparen{\mathcal Z_{1,i}-\E\hsbrackets{X}}_{i\in\hsset{1,2,\ldots,2^k}}$
 in the notation of \cref{lem:sample:mean}); Jensen's inequality;
}{that for all $k\in\N_0$ it holds that
\begin{equation}\llabel{mean-convergence}
 \hsabs{\E\hsbrackets{\mathbf{H}\hsparen{u_{k+1,1}}}-\mathbf{H}\hsparen{\E\hsbrackets{X}}}
 \le K\LpNorm{u_{k+1,1}-\E\hsbrackets{X}}_{L^r\hsparen{\Prob;\R^d}}
 \le2KM 2^{k/r-k}\dott
\end{equation}}
\argument{\cref{set:sample:antithetic.half-means}; \cref{set:sample:antithetic.positive-increment}; \lref{function-bounds};
 the assumption that $\mathbf{H}\in C\hsparen{\R^d,\R^{\mathfrak d}}$;
 the assumption that $\mathcal J_1$ and $\hsparen{\mathcal Z_{1,1},\mathcal Z_{1,2},\ldots}$ are independent;
}{that for all $E\in\sigma\hsparen{\mathcal J_1}$, $F\in\sigma\hsparen{\mathbf{H}\hsparen{\mathcal Z_{1,1}},\Delta_{\ell,1}\colon\ell\in\N}$ it holds that
\begin{equation}\llabel{level-factorization}
 \Prob\hsparen{E\cap F}=\Prob\hsparen{E}\Prob\hsparen{F}\dott
\end{equation}}
\argument{the assumption that for all $\ell\in\N_0$ it holds that
 $\Prob\hsparen{\mathcal J_1=\ell}=\hsparen{1-q}q^\ell$;
}{that for all $\ell\in\N_0$ it holds that
\begin{equation}\llabel{level-tail}
 \textstyle\Prob\hsparen{\mathcal J_1\ge\ell}
 =\sum_{k=\ell}^\infty\hsparen{1-q}q^k=q^\ell\dott
\end{equation}}
\argument{\lref{function-bounds}; \lref{exponent-relations}; \lref{eq:sample:sum-increment-bound};
 \lref{level-factorization}; \lref{level-tail};
 H\"older's inequality;
}{that
\begin{equation}\llabel{absolute-sum}
 \begin{split}
 &\textstyle\E\hsbrackets[\big]{\hsabs{\mathbf{H}\hsparen{\mathcal Z_{1,1}}}}
 +\sum_{\ell=1}^\infty q^{-\ell}
 \E\hsbrackets[\big]{\mathbf1_{\hsclosedopen{\ell,\infty}}\hsparen{\mathcal J_1}\hsabs{\Delta_{\ell,1}}}\\
 &\textstyle\qquad=\E\hsbrackets[\big]{\hsabs{\mathbf{H}\hsparen{\mathcal Z_{1,1}}}}
 +\sum_{\ell=1}^\infty q^{-\ell}\Prob\hsparen{\mathcal J_1\ge\ell}
 \E\hsbrackets[\big]{\hsabs{\Delta_{\ell,1}}}\\
 &\textstyle\qquad=\E\hsbrackets[\big]{\hsabs{\mathbf{H}\hsparen{\mathcal Z_{1,1}}}}
 +\sum_{\ell=1}^\infty\E\hsbrackets[\big]{\hsabs{\Delta_{\ell,1}}}
 \le A+2^{1-1/r} KM\sum_{\ell=1}^\infty 2^{\ell/r-\ell}<\infty\dott
 \end{split}
\end{equation}}
\argument{\cref{set:sample:antithetic.half-means}; \lref{nested-sum}; \lref{exponent-relations};
 \lref{eq:increment-expectation}; \lref{mean-convergence}; \lref{level-factorization};
 \lref{level-tail}; \lref{absolute-sum};
 Fubini's theorem;
}{that
\begin{equation}\llabel{sum-mean}
 \begin{split}
 \E\hsbrackets{\mathsf S_1}
 &\textstyle=\E\hsbrackets{\mathbf{H}\hsparen{\mathcal Z_{1,1}}}
 +\sum_{\ell=1}^\infty q^{-\ell}\Prob\hsparen{\mathcal J_1\ge\ell}
 \E\hsbrackets{\Delta_{\ell,1}}\\
 &\textstyle=\lim_{k\to\infty}\hsbrackets{\E\hsbrackets{\mathbf{H}\hsparen{\mathcal Z_{1,1}}}
 +\sum_{\ell=1}^k\E\hsbrackets{\Delta_{\ell,1}}}=\lim_{k\to\infty}\E\hsbrackets{\mathbf{H}\hsparen{u_{k+1,1}}}=\mathbf{H}\hsparen{\E\hsbrackets{X}}\dott
 \end{split}
\end{equation}}
\argument{\lref{function-bounds}; the assumption that $\hsparen{\mathcal Z_{1,1}}_*\hsparen{\Prob}=X_*\hsparen{\Prob}$;
 the assumption that $\LpNorm{X-\E\hsbrackets{X}}_{L^r\hsparen{\Prob;\R^d}}\le M$;
}{that
\begin{equation}\llabel{base-moment}
 \LpNorm{\mathbf{H}\hsparen{\mathcal Z_{1,1}}-\mathbf{H}\hsparen{\E\hsbrackets{X}}}_{L^r\hsparen{\Prob;\R^{\mathfrak d}}}\le\min\hsset{2A,KM}\dott
\end{equation}}
\argument{the assumption that for all $\ell\in\N_0$ it holds that
 $\Prob\hsparen{\mathcal J_1=\ell}=\hsparen{1-q}q^\ell$; \cref{lem:sample:geometric-sum} (applied with
 $\mathcal E\curvearrowleft\R^{\mathfrak d}$, $b\curvearrowleft\min\hsset{2A,KM}$,
 $M\curvearrowleft 2^{1-1/r}KM$, $\nu\curvearrowleft1-1/r$, $\mathcal J\curvearrowleft\mathcal J_1$,
 $\hsparen{V_0,V_1,V_2,\ldots}\curvearrowleft
 \hsparen{\mathbf H\hsparen{\mathcal Z_{1,1}}-\mathbf H\hsparen{\E\hsbrackets{X}},\Delta_{1,1},\Delta_{2,1},\ldots}$
 in the notation of \cref{lem:sample:geometric-sum});
 \lref{nested-sum}; \lref{eq:sample:sum-normalization}; \lref{exponent-relations}; \lref{gap-estimate};
 \lref{eq:sample:sum-increment-bound}; \lref{level-factorization}; \lref{base-moment};
 the fact that $\sigma\hsparen{\mathbf{H}\hsparen{\mathcal Z_{1,1}}-\mathbf{H}\hsparen{\E\hsbrackets{X}},\Delta_{\ell,1}\colon\ell\in\N}
 =\sigma\hsparen{\mathbf{H}\hsparen{\mathcal Z_{1,1}},\Delta_{\ell,1}\colon\ell\in\N}$;
 H\"older's inequality;
}{that
\begin{equation}\llabel{centered-sum-moment}
 \textstyle\LpNorm{\mathsf S_1-\mathbf{H}\hsparen{\E\hsbrackets{X}}}_{L^p\hsparen{\Prob;\R^{\mathfrak d}}}
 \le\max\hsset[\Big]{\min\hsset{2A,KM},\frac{2^{1-1/r} KM}{1-q2^{1-1/r}}}
 \hsparen[\Big]{\frac{1-q}{1-2^{-\delta}}}^{1/p}
 =\mathfrak b\dott
\end{equation}}
\startnewargseq
\argument{\lref{exponent-relations}; \lref{sum-mean}; \lref{centered-sum-moment};
 the assumption that $\mathsf S_i$, $i\in\N$, are \iid;
 the triangle inequality; \cref{lem:sample:mean} (applied for every $m\in\N$ with
 $\mathcal E\curvearrowleft\R^{\mathfrak d}$,
 $\hsparen{\mathcal Z_i}_{i\in\hsset{1,2,\ldots,m}}
 \curvearrowleft\hsparen{\mathbf{H}\hsparen{\E\hsbrackets{X}}-\mathsf S_i}_{i\in\hsset{1,2,\ldots,m}}$
 in the notation of \cref{lem:sample:mean});
}{that for all $m\in\N$ it holds that
\begin{equation}\llabel{centered-average}
 \begin{split}
 &\textstyle\LpNorm[\Big]{\mathbf{H}\hsparen{\E\hsbrackets{X}}-\frac1m\sum_{i=1}^m\mathsf S_i}_{L^p\hsparen{\Prob;\R^{\mathfrak d}}}
 \textstyle=\LpNorm[\Big]{\frac1m\sum_{i=1}^m\hsparen{\mathbf{H}\hsparen{\E\hsbrackets{X}}-\mathsf S_i}}_{L^p\hsparen{\Prob;\R^{\mathfrak d}}}\\
 &\le\min\hsset{1,2m^{1/p-1}}\LpNorm{\mathsf S_1-\mathbf{H}\hsparen{\E\hsbrackets{X}}}_{L^p\hsparen{\Prob;\R^{\mathfrak d}}}
 \le\mathfrak b\min\hsset{1,2m^{1/p-1}}\dott
 \end{split}
\end{equation}}
\argument{\lref{centered-average};}{\lref{averages}\dott}
\startnewargseq
\argument{\lref{function-bounds}; \lref{eq:sample:sum-normalization}; \lref{exponent-relations}; \lref{centered-average};
 the assumption that $Y=\mathfrak R^{-1}\sum_{i=1}^{\mathfrak R}\mathsf S_i$; the triangle inequality;
}{that
\begin{equation}\llabel{output-moment}
 \begin{split}
 \LpNorm{Y}_{L^p\hsparen{\Prob;\R^{\mathfrak d}}}
 &\le\hsabs{\mathbf{H}\hsparen{\E\hsbrackets{X}}}+\LpNorm{Y-\mathbf{H}\hsparen{\E\hsbrackets{X}}}_{L^p\hsparen{\Prob;\R^{\mathfrak d}}}\\
 &\le A+2\mathfrak b\mathfrak R^{1/p-1}\le A+\max\hsset{1,A}\le2\max\hsset{1,A}\dott
 \end{split}
\end{equation}}
\argument{\lref{sum-mean}; \lref{output-moment};
 the assumption that $Y=\mathfrak R^{-1}\sum_{i=1}^{\mathfrak R}\mathsf S_i$;
 the assumption that $\mathsf S_i$, $i\in\N$, are \iid;
}{\lref{output}\dott}
\startnewargseq
\argument{\lref{eq:nested-parameters}; \lref{eq:sample:sum-normalization}; \lref{exponent-relations};
 \lref{gap-estimate}; the fact that for all $x\in\hsparen{0,\infty}$ it holds that
 $\hsparen{1-e^{-x}}^{-1}\le1+x^{-1}$;
}{that $\hsparen{1-2^{-\delta}}^{-1}\le1+4\hsbrackets{\theta\ln2}^{-1}n\le16\theta^{-1}n$,
that $\hsbrackets{1-q2^{1-1/r}}^{-1}2^{1-1/r}\le2+2\sqrt2<5$, and that
\begin{equation}\llabel{eq:nestedb-le}
 \textstyle\mathfrak b\le5KM\hsparen[\Big]{\frac{16n}{\theta}}^{1/p}\dott
\end{equation}}
\argument{\lref{eq:nested-parameters}; \lref{eq:sample:sum-normalization};
 \lref{eq:nestedb-le};
 the fact that $\hsparen{1-\theta}p\le\hsparen{2-\theta}\hsparen{p-1}$;
 the fact that for all $x\in\hsclosedopen{0,\infty}$, $a\in\hsclosedopen{1,\infty}$ it holds that $1+x^a\le\hsparen{1+x}^a$;
}{that
\begin{equation}\llabel{replication-estimate}
 \begin{split}
 \mathfrak R
 &\textstyle\le1+\hsparen[\Big]{\frac{2\mathfrak b}{\max\hsset{1,A}}}^{p/\hsparen{p-1}}
 \le1+\hsparen[\Big]{\frac{10KM}{\max\hsset{1,A}}}^{p/\hsparen{p-1}}\hsparen[\Big]{\frac{16n}{\theta}}^{1/\hsparen{p-1}}\\
 &\textstyle\le\hsparen[\Big]{\frac{160}{\theta}}^{\hsparen{2-\theta}/\hsparen{1-\theta}}
 n^{1/\hsparen{1-\theta}}\hsparen[\Big]{1+\frac{KM}{\max\hsset{1,A}}}^{\hsparen{2-\theta}/\hsparen{1-\theta}}\\
 &\textstyle\le\hsparen[\Big]{\frac{10^6}{\theta}}^{4/\hsparen{1-\theta}}
 n^{1/\hsparen{1-\theta}}\hsparen[\Big]{1+\frac{KM}{\max\hsset{1,A}}}^{\hsparen{2-\theta}/\hsparen{1-\theta}}\dott
 \end{split}
\end{equation}}
\argument{\lref{replication-estimate};}{\lref{replication}\dott}
\end{aproof}

\begin{athm}{proposition}{prop:sample:sum-work}
Assume \cref{set:cost:work}, let $\hsparen{\Omega,\mathcal S,\Prob}$ be a probability space, let $q\in\hsparen{0,1/2}$,
$d,\mathfrak d,\mathcal R\in\N$,
let $\mathcal J_i\colon\Omega\to\N_0$, $i\in\hsset{1,2,\ldots,\mathcal R}$, be \iid\ \RVs\ with
\begin{equation}\llabel{level-law}
 \forall\,k\in\N_0\colon\Prob\hsparen{\mathcal J_1=k}=\hsparen{1-q}q^k,
\end{equation}
let $\mathcal Z_{i,k}\colon\Omega\to\R^d$,
$\hsparen{i,k}\in\hsset{1,2,\ldots,\mathcal R}\times\N$, be \iid\ \RVs,
let $\mathcal G=\sigma\hsparen{\mathcal J_1,\mathcal J_2,\ldots,\mathcal J_{\mathcal R}}$,
assume that $\hsparen{\mathcal J_1,\mathcal J_2,\ldots,\mathcal J_{\mathcal R}}$ and
$\hsparen{\mathcal Z_{i,k}}_{\hsparen{i,k}\in\hsset{1,2,\ldots,\mathcal R}\times\N}$ are independent,
for every $i\in\hsset{1,2,\ldots,\mathcal R}$ let $\mathbf H_i\colon\R^d\times\Omega\to\R^{\mathfrak d}$ be a function,
for every $\ell\in\N_0$, $i\in\hsset{1,2,\ldots,\mathcal R}$ let $u_{\ell,i}\colon\Omega\to\R^d$,
$h_{\ell,i}\colon\Omega\to\R^{\mathfrak d}$, and $S_{\ell,i}\colon\Omega\to\R^{\mathfrak d}$ be functions,
assume for all $i\in\hsset{1,2,\ldots,\mathcal R}$ that
\begin{equation}\llabel{base}
 u_{0,i}=\mathcal Z_{i,1}
 \qquad\text{and}\qquad
 S_{0,i}=h_{0,i}=\mathbf H_i\hsparen{u_{0,i}},
\end{equation}
for every $\ell\in\N$, $i\in\hsset{1,2,\ldots,\mathcal R}$ let
$v_{\ell,i}\colon\Omega\to\R^d$ satisfy
\begin{equation}\llabel{block-means}
 \textstyle v_{\ell,i}=\frac{1}{2^{\ell-1}}\sum_{k=2^{\ell-1}+1}^{2^\ell}\mathcal Z_{i,k}
 \qquad\text{and}\qquad
 u_{\ell,i}=\frac{u_{\ell-1,i}+v_{\ell,i}}{2},
\end{equation}
assume for all $\ell\in\N$, $i\in\hsset{1,2,\ldots,\mathcal R}$ that
$h_{\ell,i}=\mathbf H_i\hsparen{u_{\ell,i}}$ and
\begin{equation}\llabel{update}
 S_{\ell,i}=S_{\ell-1,i}
 +q^{-\ell}\hsbrackets[\bigg]{h_{\ell,i}
 -\frac{h_{\ell-1,i}+\mathbf H_i\hsparen{v_{\ell,i}}}{2}},
\end{equation}
let $Y\colon\Omega\to\R^{\mathfrak d}$ satisfy
\begin{equation}\llabel{average}
 \textstyle Y=\frac{1}{\mathcal R}\sum_{i=1}^{\mathcal R}S_{\mathcal J_i,i},
\end{equation}
let $\mathcal M\colon\Omega\to\N_0$ and $\mathfrak N\colon\Omega\to\N_0$ satisfy
\begin{equation}\llabel{total-counts}
 \mathcal M=\sum_{i=1}^{\mathcal R}2^{\mathcal J_i}
 \qquad\text{and}\qquad
 \mathfrak N=\sum_{i=1}^{\mathcal R}\hsparen{1+2\mathcal J_i},
\end{equation}
let $I=\hsset{0}\cup\hsparen{\hsset{1,2}\times\hsset{1,2,\ldots,\mathcal R}}$,
let $\Lambda=\hsset{0}\cup\hsparen{\hsset{1}\times I}$,
let
$\mathsf F_0\colon\Omega\times\hsset{\varnothing}\to\R^{\mathcal R}$ and $c_0\colon\Omega\times\hsset{\varnothing}\to\hsbrackets{0,\infty}$ be functions,
for every $i\in\hsset{1,2,\ldots,\mathcal R}$ let
$\mathsf F_{\hsparen{1,i}}\colon\Omega\times\N\to\R^d$,
$\mathsf F_{\hsparen{2,i}}\colon\Omega\times\R^d\to\R^{\mathfrak d}$,
$c_{\hsparen{1,i}}\colon\Omega\times\N\to\hsbrackets{0,\infty}$,
and $c_{\hsparen{2,i}}\colon\Omega\times\R^d\to\hsbrackets{0,\infty}$ be functions,
for every $\alpha\in I$ let $k_\alpha\in\N_0$, $l_\alpha\in\N$, and let $U_\alpha$ be a set,
assume $\hsparen{k_0,l_0,U_0}=\hsparen{0,\mathcal R,\hsset{\varnothing}}$,
assume for all $i\in\hsset{1,2,\ldots,\mathcal R}$ that
$\hsparen{k_{\hsparen{1,i}},l_{\hsparen{1,i}},U_{\hsparen{1,i}}}=\hsparen{1,d,\N}$ and
$\hsparen{k_{\hsparen{2,i}},l_{\hsparen{2,i}},U_{\hsparen{2,i}}}=\hsparen{d,\mathfrak d,\R^d}$,
assume for all $i\in\hsset{1,2,\ldots,\mathcal R}$, $k\in\N$, $x\in\R^d$ that
$\mathsf F_0\hsparen{\cdot,\varnothing}=\hsparen{\mathcal J_1,\mathcal J_2,\ldots,\mathcal J_{\mathcal R}}$,
$\mathsf F_{\hsparen{1,i}}\hsparen{\cdot,k}=\mathcal Z_{i,k}$, and
\begin{equation}\llabel{oracle-values}
 \mathsf F_{\hsparen{2,i}}\hsparen{\cdot,x}=\mathbf H_i\hsparen{x,\cdot},
\end{equation}
let $\mathfrak C\colon\Omega\to\hsclosedopen{0,\infty}$ satisfy
\begin{equation}\llabel{level-cost}
 \mathfrak C=c_0\hsparen{\cdot,\varnothing}
 \le8\sum_{i=1}^{\mathcal R}\hsparen{\mathcal J_i+1},
\end{equation}
let $\mathcal O\colon\Omega\to\hsbrackets{0,\infty}$ satisfy for all $\omega\in\Omega$ that
\begin{equation}\llabel{samples-and-evaluations}
 \begin{split}
 \mathcal O\hsparen{\omega}\ge{}&
 \sum_{i=1}^{\mathcal R}\hsbrackets[\bigg]{
 \sum_{k=1}^{2^{\mathcal J_i\hsparen{\omega}}}c_{\hsparen{1,i}}\hsparen{\omega,k}
 +c_{\hsparen{2,i}}\hsparen{\omega,u_{0,i}\hsparen{\omega}}}\\
 &+\sum_{i=1}^{\mathcal R}\sum_{\ell=1}^{\mathcal J_i\hsparen{\omega}}
 \hsbrackets[\big]{
 c_{\hsparen{2,i}}\hsparen{\omega,v_{\ell,i}\hsparen{\omega}}
 +c_{\hsparen{2,i}}\hsparen{\omega,u_{\ell,i}\hsparen{\omega}}},
 \end{split}
\end{equation}
and assume that $\mathfrak C$ and $\mathcal O$ are measurable \cfload.
Then there exist
$\mathcal A\in\programspace\hsparen[\big]{\Omega,\hsparen{k_\alpha,l_\alpha,U_\alpha,\mathsf F_\alpha,c_\alpha}_{\alpha\in I},\mathfrak d}$,
a measurable $\mathcal W\colon\Omega\to\hsbrackets{0,\infty}$,
a measurable $\mathcal T\colon\Omega\to\hsbrackets{0,\infty}$,
and $\hsparen{\mathcal K_i,\mathfrak K_i}\in\hsparen{\N_0^\Omega}^2$, $i\in\hsset{1,2,\ldots,\mathcal R}$,
such that
\begin{enumerate}[label=(\roman*)]
\item\llabel{computation} it holds for all $i\in\hsset{1,2,\ldots,\mathcal R}$ that
\begin{equation}\llabel{computation-identities}
 \begin{gathered}
 \programoutput\hsparen{\mathcal A,\cdot}=Y,
 \qquad
 \mathcal T=\mathcal W+\mathcal O,\\
 \programcost\hsparen{\mathcal A,\Lambda,\cdot}\le\mathcal T
 ,\qquad
 \programcost\hsparen{\mathcal A,\hsset{0,\hsparen{1,0}},\cdot}\le\mathcal W,\\
 \mathcal K_i=\programcalls\hsparen{\mathcal A,\hsset{\hsparen{1,\hsparen{1,i}}},\cdot}
 ,\quad\text{and}\quad
 \mathfrak K_i=\programcalls\hsparen{\mathcal A,\hsset{\hsparen{1,\hsparen{2,i}}},\cdot},
 \end{gathered}
\end{equation}
\item\llabel{pathwise} it holds for all $i\in\hsset{1,2,\ldots,\mathcal R}$ that
$\mathcal K_i=2^{\mathcal J_i}$ and $\mathfrak K_i=1+2\mathcal J_i$,
\item\llabel{counts} it holds that
$\E\hsbrackets{\mathcal M}=\frac{\mathcal R\hsparen{1-q}}{1-2q}$ and
$\E\hsbrackets{\mathfrak N}=\frac{\mathcal R\hsparen{1+q}}{1-q}$,
\item\llabel{arithmetic} it holds that
$\mathcal W\le128\mathfrak d\mathcal R+
128\sum_{i=1}^{\mathcal R}\hsbrackets{d2^{\mathcal J_i}+\hsparen{d+\mathfrak d+1}\hsparen{\mathcal J_i+1}}$,
\item\llabel{work} it holds for all $W_1,W_2\in\hsclosedopen{0,\infty}$ with
$\Prob\hsparen{\E\hsbrackets{\mathcal O\mid\mathcal G}\le W_1\mathcal M+W_2\mathfrak N}=1$ that
\begin{equation}\llabel{eq:sample:sum-work}
 \textstyle\E\hsbrackets{\mathcal T}\le
 \frac{\mathcal R\hsparen{1-q}}{1-2q}\hsparen{W_1+128d}
 +\frac{\mathcal R\hsparen{1+q}}{1-q}\hsbrackets{W_2+128\hsparen{d+\mathfrak d+1}}+128\mathfrak d\mathcal R,
\end{equation}
\item\llabel{scheduling} it holds for all
$E\in\sigma\hsparen{\mathcal Z_{i,k}\colon\hsparen{i,k}\in\hsset{1,2,\ldots,\mathcal R}\times\N}$, $F\in\mathcal G$ that
$\Prob\hsparen{E\cap F}=\Prob\hsparen{E}\Prob\hsparen{F}$, and
\item\llabel{conditional} it holds for all $W_1,W_2\in\hsclosedopen{0,\infty}$ with
$\Prob\hsparen{\E\hsbrackets{\mathcal O\mid\mathcal G}\le W_1\mathcal M+W_2\mathfrak N}=1$ that
$\Prob\hsparen{\E\hsbrackets{\mathcal T\mid\mathcal G}\le\E\hsbrackets{\mathcal W\mid\mathcal G}+W_1\mathcal M+W_2\mathfrak N}=1$.
\end{enumerate}
\cfout
\end{athm}
\begin{aproof}
Throughout this proof let $M=11+\mathcal R+3d+5\mathfrak d$,
let $R=\hsset{1,2,\ldots,M}$, let
$D=\hsset{0,1}\cup\hsparen{\hsset{1,2,\ldots,\mathcal R}\times\hsset{1,2,\ldots,6}}\cup\hsset{\hsparen{\mathcal R+1,1}}$,
let $\mathscr D=D\cup\hsparen{\hsset{6}\times R^2\times D^2}$,
let $\theta\colon\mathscr D\times\R^M\to D$ satisfy for all $p,\xi,\eta\in D$, $a,b\in R$,
$y=\hsparen{y_1,\ldots,y_M}\in\R^M$ that
\begin{equation}\llabel{branch}
 \theta\hsparen{p,y}=p\qquad\text{and}\qquad
 \theta\hsparen{\hsparen{6,a,b,\xi,\eta},y}=
 \begin{cases}\xi&\colon y_a\le y_b\\ \eta&\colon y_a>y_b,\end{cases}
\end{equation}
let $r,m,n,t,w,f\in R$ satisfy $\hsparen{r,m,n,t,w,f}=\hsparen{1,2,3,4,5,6}$,
for every $j\in\hsset{0,1,2,3,4}$ let $\gamma_j=7+j$,
for every $i\in\hsset{1,2,\ldots,\mathcal R}$ let $L_i=11+i$,
let $\mathsf U=\hsparen{\mathsf U_1,\ldots,\mathsf U_d}$,
$\mathsf V=\hsparen{\mathsf V_1,\ldots,\mathsf V_d}$,
$\mathsf Z=\hsparen{\mathsf Z_1,\ldots,\mathsf Z_d}\in R^d$ satisfy for all $k\in\N$ with $k\le d$ that
\begin{equation}\llabel{input-register-addresses}
 \hsparen{\mathsf U_k,\mathsf V_k,\mathsf Z_k}
 =\hsparen{L_{\mathcal R}+k,L_{\mathcal R}+d+k,L_{\mathcal R}+2d+k},
\end{equation}
let $\mathsf H=\hsparen{\mathsf H_1,\ldots,\mathsf H_{\mathfrak d}}$,
$\mathsf S=\hsparen{\mathsf S_1,\ldots,\mathsf S_{\mathfrak d}}$,
$\mathsf G=\hsparen{\mathsf G_1,\ldots,\mathsf G_{\mathfrak d}}$,
$\mathsf Y=\hsparen{\mathsf Y_1,\ldots,\mathsf Y_{\mathfrak d}}$,
$\mathsf P=\hsparen{\mathsf P_1,\ldots,\mathsf P_{\mathfrak d}}\in R^{\mathfrak d}$ satisfy for all $k\in\N$ with $k\le \mathfrak d$ that
\begin{equation}\llabel{output-register-addresses}
 \hsparen{\mathsf H_k,\mathsf S_k,\mathsf G_k,\mathsf Y_k,\mathsf P_k}
 =\hsparen{M-5\mathfrak d+k,M-4\mathfrak d+k,M-3\mathfrak d+k,M-2\mathfrak d+k,M-\mathfrak d+k},
\end{equation}
for every $a\in R$ let $x_a\colon\R^M\to\R$ satisfy for all $y=\hsparen{y_1,\ldots,y_M}\in\R^M$ that $x_a\hsparen{y}=y_a$,
let $x_{\varnothing}\colon\R^M\to\hsset{\varnothing}$ satisfy for all $y\in\R^M$ that $x_{\varnothing}\hsparen{y}=\varnothing$,
for every $j\in\N$, $Q=\hsparen{Q_1,\ldots,Q_j}\in R^j$ let $x_Q\colon\R^M\to\R^j$ satisfy
for all $y=\hsparen{y_1,\ldots,y_M}\in\R^M$ that
\begin{equation}\llabel{tuple-register-read}
 x_Q\hsparen{y}=
 \begin{cases}
 \hsparen{y_{Q_1}}&\colon j=1\\
 \hsparen{y_{Q_1},y_{Q_2},\ldots,y_{Q_j}}&\colon j\ge2,
 \end{cases}
\end{equation}
let $\mathscr I=\bigcup_{j=1}^{\infty}\hsparen{\R\cup\hsset{\varnothing}\cup\bigcup_{k=1}^{\infty}R^k}^{j}$,
let $\hsparen{\delta_p}_{p\in D}\in\mathscr D^D$ satisfy for all $i\in\hsset{1,2,\ldots,\mathcal R}$ that
\begin{equation}\llabel{initial-transfers}
 \delta_0=\delta_{\hsparen{\mathcal R+1,1}}=0
 \qquad\text{and}\qquad \delta_1=\hsparen{1,1},
\end{equation}
\begin{equation}\llabel{row-transfers}
 \delta_{\hsparen{i,1}}=\delta_{\hsparen{i,5}}=\hsparen{i,2},\qquad
 \delta_{\hsparen{i,3}}=\hsparen{i,4},\qquad\text{and}\qquad
 \delta_{\hsparen{i,6}}=\hsparen{i+1,1},
\end{equation}
\begin{equation}\llabel{conditional-transfers}
 \delta_{\hsparen{i,2}}=\hsparen{6,r,\gamma_0,\hsparen{i,6},\hsparen{i,3}}
 \qquad\text{and}\qquad
 \delta_{\hsparen{i,4}}=\hsparen{6,t,n,\hsparen{i,5},\hsparen{i,4}},
\end{equation}
for every $p\in D$ let $\mathscr H_p\subseteq\Omega\times\R^M$ satisfy
\begin{equation}\llabel{block-domain}
 \mathscr H_p=
 \begin{cases}
 \hsset{\hsparen{\omega,y}\in\Omega\times\R^M\colon x_n\hsparen{y}+1\in\N}
 &\colon p\in\hsset{1,2,\ldots,\mathcal R}\times\hsset{4}\\
 \hsset{\hsparen{\omega,y}\in\Omega\times\R^M\colon x_m\hsparen{y}\ne0}
 &\colon p\in\hsset{1,2,\ldots,\mathcal R}\times\hsset{5}\\
 \Omega\times\R^M&\colon p\in D\backslash\hsparen{\hsset{1,2,\ldots,\mathcal R}\times\hsset{4,5}},
 \end{cases}
\end{equation}
let $G_0,G_1\in\hsparen{\R^M}^{\Omega\times\R^M}$ satisfy for all $\omega\in\Omega$, $y\in\R^M$ that
$G_0\hsparen{\omega,y}=y$ and
\begin{equation}\llabel{first-block}
 \begin{split}
 G_1\hsparen{\omega,y}=\operatorname{rep}_{M,5+\mathcal R+\mathfrak d}\hsparen[\big]{&
 y,\hsparen{\gamma_0,\gamma_1,\gamma_2,\gamma_3,\gamma_4,L_1,L_2,\ldots,L_{\mathcal R}}\mathbin{\tupleconcat}\mathsf P,\,\hsparen{0,1,2,q,\mathcal R}\mathbin{\tupleconcat}\mathsf F_0\hsparen{\omega,\varnothing}\mathbin{\tupleconcat}0_{\R^{\mathfrak d}}},
 \end{split}
\end{equation}
for every $i\in\hsset{1,2,\ldots,\mathcal R}$ let $G_{\hsparen{i,1}}\colon\Omega\times\R^M\to\R^M$
satisfy for all $\omega\in\Omega$, $y\in\R^M$, $u\in\R^d$, $h\in\R^{\mathfrak d}$
with $u=\mathsf F_{\hsparen{1,i}}\hsparen{\omega,1}$ and $h=\mathsf F_{\hsparen{2,i}}\hsparen{\omega,u}$ that
\begin{equation}\llabel{row-initialization}
 \begin{split}
 G_{\hsparen{i,1}}\hsparen{\omega,y}=\operatorname{rep}_{M,4+d+2\mathfrak d}\hsparen[\Big]{&
 y,\hsparen{r,m,n,w}\mathbin{\tupleconcat}\mathsf U\mathbin{\tupleconcat}\mathsf H\mathbin{\tupleconcat}\mathsf S,\,\hsparen{x_{L_i}\hsparen{y},1,1,1}\mathbin{\tupleconcat}u\mathbin{\tupleconcat}h\mathbin{\tupleconcat}h},
 \end{split}
\end{equation}
let $G_{\hsparen{i,2}},G_{\hsparen{i,3}}\in\hsparen{\R^M}^{\Omega\times\R^M}$
satisfy for all $\omega\in\Omega$, $y\in\R^M$ that
\begin{equation}\llabel{level-test}
 G_{\hsparen{i,2}}\hsparen{\omega,y}=y
 \qquad\text{and}\qquad
 G_{\hsparen{i,3}}\hsparen{\omega,y}
 =\operatorname{rep}_{M,1+d}\hsparen{y,\hsparen{t}\mathbin{\tupleconcat}\mathsf V,\hsparen{2x_m\hsparen{y}}\mathbin{\tupleconcat}0_{\R^d}},
\end{equation}
let $G_{\hsparen{i,4}}\colon\mathscr H_{\hsparen{i,4}}\to\R^M$
satisfy for all $\hsparen{\omega,y}\in\mathscr H_{\hsparen{i,4}}$, $z\in\R^d$
with $z=\mathsf F_{\hsparen{1,i}}\hsparen{\omega,x_n\hsparen{y}+1}$ that
\begin{equation}\llabel{sample-block}
 \begin{split}
 G_{\hsparen{i,4}}\hsparen{\omega,y}=\operatorname{rep}_{M,1+2d}\hsparen[\Big]{&
 y,\hsparen{n}\mathbin{\tupleconcat}\mathsf Z\mathbin{\tupleconcat}\mathsf V,\,\hsparen{x_n\hsparen{y}+1}\mathbin{\tupleconcat}z\mathbin{\tupleconcat}\hsparen{x_{\mathsf V}\hsparen{y}+z}},
 \end{split}
\end{equation}
let $G_{\hsparen{i,5}}\colon\mathscr H_{\hsparen{i,5}}\to\R^M$
satisfy for all $\hsparen{\omega,y}\in\mathscr H_{\hsparen{i,5}}$,
$u,v\in\R^d$, $g,h\in\R^{\mathfrak d}$, $a\in\R$ with
$v=\frac{x_{\mathsf V}\hsparen{y}}{x_m\hsparen{y}}$, $u=\frac{x_{\mathsf U}\hsparen{y}+v}{2}$,
$g=\mathsf F_{\hsparen{2,i}}\hsparen{\omega,v}$, $h=\mathsf F_{\hsparen{2,i}}\hsparen{\omega,u}$, and $a=\frac{x_w\hsparen{y}}{q}$ that
\begin{equation}\llabel{update-block}
 \begin{split}
 &G_{\hsparen{i,5}}\hsparen{\omega,y}
 =\operatorname{rep}_{M,3+2d+4\mathfrak d}\hsparen[\bigg]{
 y,\hsparen{r,m,w}\mathbin{\tupleconcat}\mathsf V\mathbin{\tupleconcat}\mathsf U\mathbin{\tupleconcat}\mathsf G
 \mathbin{\tupleconcat}\mathsf Y\mathbin{\tupleconcat}\mathsf H\mathbin{\tupleconcat}\mathsf S,\\
 &\qquad\hsparen{x_r\hsparen{y}-1,x_t\hsparen{y},a}\mathbin{\tupleconcat}v\mathbin{\tupleconcat}u\mathbin{\tupleconcat}g
 \mathbin{\tupleconcat}h\mathbin{\tupleconcat}h
 \mathbin{\tupleconcat}\hsparen[\bigg]{x_{\mathsf S}\hsparen{y}+a\hsparen[\bigg]{h-\frac{x_{\mathsf H}\hsparen{y}+g}{2}}}},
 \end{split}
\end{equation}
and let $G_{\hsparen{i,6}}\colon\Omega\times\R^M\to\R^M$
satisfy for all $\omega\in\Omega$, $y\in\R^M$ that
\begin{equation}\llabel{output-blocks}
 G_{\hsparen{i,6}}\hsparen{\omega,y}
 =\operatorname{rep}_{M,\mathfrak d}\hsparen{y,\mathsf P,x_{\mathsf P}\hsparen{y}+x_{\mathsf S}\hsparen{y}},
\end{equation}
let $G_{\hsparen{\mathcal R+1,1}}\colon\Omega\times\R^M\to\R^M$
satisfy for all $\omega\in\Omega$, $y\in\R^M$ that
\begin{equation}\llabel{terminal-block}
 G_{\hsparen{\mathcal R+1,1}}\hsparen{\omega,y}
 =\operatorname{rep}_{M,\mathfrak d}\hsparen[\bigg]{y,\mathsf P,\frac{x_{\mathsf P}\hsparen{y}}{\mathcal R}},
\end{equation}
let $J=D\backslash\hsset{0}$, let $\mathbf{O}\subseteq J^2$ satisfy
\begin{equation}\llabel{block-order}
 \mathbf{O}=\hsparen{\hsset{1}\times\hsparen{J\backslash\hsset{1}}}
 \cup\hsset[\big]{\hsparen{\hsparen{i,h},\hsparen{j,k}}\in\hsparen{J\backslash\hsset{1}}^2\colon 6i+h<6j+k},
\end{equation}
let $\varepsilon_f=\hsparen{\hsparen{0,f,0}}$, let $\hsparen{s_p}_{p\in J}\in\N^J$, let
$\hsparen{\mathfrak L_p}_{p\in J}\in\prod_{p\in J}\hsparen{\mathscr I}^{s_p}$ satisfy for all $i\in\hsset{1,2,\ldots,\mathcal R}$ that
\begin{equation}\llabel{initial-prefixes}
 \begin{split}
 \mathfrak L_1={}&\hsparen{\hsparen{0,\gamma_0,0},\hsparen{0,\gamma_1,1},\hsparen{0,\gamma_2,2},
 \hsparen{0,\gamma_3,q},\hsparen{0,\gamma_4,\mathcal R},\hsparen{7,0,\varnothing,\hsparen{L_1,L_2,\ldots,L_{\mathcal R}}}}\\
 &{}\mathbin{\tupleconcat}\hsparen[\bigg]{\mathop{\tupleconcat}\nolimits_{k=1}^{\mathfrak d}\hsparen{\hsparen{0,\mathsf P_k,0}}}\mathbin{\tupleconcat}\varepsilon_f,
 \end{split}
\end{equation}
\begin{equation}\llabel{row-start-prefixes}
 \begin{split}
 \mathfrak L_{\hsparen{i,1}}={}&\hsparen{\hsparen{1,r,L_i},\hsparen{0,m,1},\hsparen{0,n,1},\hsparen{0,w,1},
 \hsparen{7,\hsparen{1,i},\hsparen{n},\mathsf U},\hsparen{7,\hsparen{2,i},\mathsf U,\mathsf H}}\\
 &{}\mathbin{\tupleconcat}\hsparen[\bigg]{\mathop{\tupleconcat}\nolimits_{k=1}^{\mathfrak d}\hsparen{\hsparen{1,\mathsf S_k,\mathsf H_k}}}\mathbin{\tupleconcat}\varepsilon_f,
 \end{split}
\end{equation}
\begin{equation}\llabel{test-prefixes}
 \mathfrak L_{\hsparen{i,2}}=\varepsilon_f,\qquad
 \mathfrak L_{\hsparen{i,3}}=\hsparen{\hsparen{4,t,\gamma_2,m}}
 \mathbin{\tupleconcat}\hsparen[\bigg]{\mathop{\tupleconcat}\nolimits_{k=1}^{d}\hsparen{\hsparen{0,\mathsf V_k,0}}}\mathbin{\tupleconcat}\varepsilon_f,
\end{equation}
\begin{equation}\llabel{sample-prefixes}
 \mathfrak L_{\hsparen{i,4}}=\hsparen{\hsparen{2,n,n,\gamma_1},\hsparen{7,\hsparen{1,i},\hsparen{n},\mathsf Z}}
 \mathbin{\tupleconcat}\hsparen[\bigg]{\mathop{\tupleconcat}\nolimits_{k=1}^{d}\hsparen{\hsparen{2,\mathsf V_k,\mathsf V_k,\mathsf Z_k}}}\mathbin{\tupleconcat}\varepsilon_f,
\end{equation}
\begin{equation}\llabel{update-prefixes}
 \begin{split}
 \mathfrak L_{\hsparen{i,5}}={}&\hsparen[\bigg]{\mathop{\tupleconcat}\nolimits_{k=1}^{d}\hsparen{\hsparen{5,\mathsf V_k,\mathsf V_k,m}}}
 \mathbin{\tupleconcat}\hsparen[\bigg]{\mathop{\tupleconcat}\nolimits_{k=1}^{d}\hsparen{\hsparen{2,f,\mathsf U_k,\mathsf V_k},\hsparen{5,\mathsf U_k,f,\gamma_2}}}\\
 &{}\mathbin{\tupleconcat}\hsparen{\hsparen{7,\hsparen{2,i},\mathsf V,\mathsf G},\hsparen{7,\hsparen{2,i},\mathsf U,\mathsf Y},\hsparen{5,w,w,\gamma_3}}\\
 &{}\mathbin{\tupleconcat}\hsparen[\Bigg]{\mathop{\tupleconcat}\nolimits_{k=1}^{\mathfrak d}\hsparen[\Bigg]{\begin{aligned}
 &\hsparen{2,f,\mathsf H_k,\mathsf G_k},\hsparen{5,f,f,\gamma_2},\hsparen{3,f,\mathsf Y_k,f},\\
 &\hsparen{4,f,w,f},\hsparen{2,\mathsf S_k,\mathsf S_k,f}
 \end{aligned}}}\\
 &{}\mathbin{\tupleconcat}\hsparen[\bigg]{\mathop{\tupleconcat}\nolimits_{k=1}^{\mathfrak d}\hsparen{\hsparen{1,\mathsf H_k,\mathsf Y_k}}}
 \mathbin{\tupleconcat}\hsparen{\hsparen{3,r,r,\gamma_1},\hsparen{1,m,t}}\mathbin{\tupleconcat}\varepsilon_f,
 \end{split}
\end{equation}
\begin{equation}\llabel{output-prefixes}
 \mathfrak L_{\hsparen{i,6}}=\hsparen[\bigg]{\mathop{\tupleconcat}\nolimits_{k=1}^{\mathfrak d}\hsparen{\hsparen{2,\mathsf P_k,\mathsf P_k,\mathsf S_k}}}\mathbin{\tupleconcat}\varepsilon_f,
 \qquad
 \mathfrak L_{\hsparen{\mathcal R+1,1}}=\hsparen[\bigg]{\mathop{\tupleconcat}\nolimits_{k=1}^{\mathfrak d}\hsparen{\hsparen{5,\mathsf P_k,\mathsf P_k,\gamma_4}}}\mathbin{\tupleconcat}\varepsilon_f,
\end{equation}
\begin{equation}\llabel{prefix-lengths}
 \begin{gathered}
 s_1=7+\mathfrak d,\qquad s_{\hsparen{\mathcal R+1,1}}=\mathfrak d+1,\qquad\text{and}\\
 \hsparen{s_{\hsparen{i,1}},s_{\hsparen{i,2}},\ldots,s_{\hsparen{i,6}}}=\hsparen{7+\mathfrak d,1,d+2,d+3,3d+6\mathfrak d+6,\mathfrak d+1},
 \end{gathered}
\end{equation}
let $N=\sum_{p\in J}\hsparen{s_p+1}$,
let $\lambda\colon D\to\hsset{0,1,\ldots,N}$ satisfy for all $p\in J$ that
\begin{equation}\llabel{instruction-address}
 \textstyle \lambda\hsparen{0}=0\qquad\text{and}\qquad
 \lambda\hsparen{p}=1+\sum_{\zeta\in J\colon\hsparen{\zeta,p}\in\mathbf{O}}\hsparen{s_\zeta+1},
\end{equation}
let $T\colon\mathscr D\to\mathscr I$ satisfy for all $p,\xi,\eta\in D$, $a,b\in R$ that
\begin{equation}\llabel{jump-code}
 T\hsparen{p}=\hsparen{1,\gamma_0,\gamma_0,\lambda\hsparen{p}}
 \qquad\text{and}\qquad
 T\hsparen{\hsparen{6,a,b,\xi,\eta}}=\hsparen{6,a,b,\lambda\hsparen{\xi},\lambda\hsparen{\eta}},
\end{equation}
let $\tau=\hsparen{\tau_1,\ldots,\tau_N}\in\hsparen{\mathscr I}^N$ satisfy
for all $p\in J$, $j\in\N_0$ with $j\le s_p$ that
\begin{equation}\llabel{scalar-code}
 \tau_{\lambda\hsparen{p}+j}=
 \begin{cases}
 \coord{\mathfrak L_p}{j+1}\mathbin{\tupleconcat}\hsparen{\lambda\hsparen{p}+j+1}&\colon j<s_p\\
 T\hsparen{\delta_p}&\colon j=s_p,
 \end{cases}
\end{equation}
let $\mathcal A=\hsparen{\Omega,\hsparen{k_\alpha,l_\alpha,U_\alpha,\mathsf F_\alpha,c_\alpha}_{\alpha\in I},M,N,\mathfrak d,\mathsf P,\tau}$,
and let $P\colon\N_0\times\Omega\to D$ and $Z\colon\N_0\times\Omega\to\R^M$
satisfy for all $\nu\in\N_0$, $\omega\in\Omega$, $p\in D$, $y\in\R^M$
with $p=P\hsparen{\nu,\omega}$ and $y=Z\hsparen{\nu,\omega}$ that $P\hsparen{0,\omega}=1$, $Z\hsparen{0,\omega}=0$, and
\begin{equation}\llabel{trace-step}
 \hsparen{P\hsparen{\nu+1,\omega},Z\hsparen{\nu+1,\omega}}=
 \begin{cases}
 \hsparen{\theta\hsparen{\delta_p,G_p\hsparen{\omega,y}},G_p\hsparen{\omega,y}}&\colon \hsparen{\omega,y}\in \mathscr H_p\\
 \hsparen{0,y}&\colon \hsparen{\omega,y}\notin\mathscr H_p\ifnocf.
 \end{cases}
\end{equation}
\cfload[.]
\startnewargseq
\cfadd{def:cost:register}
\argument{\lref{oracle-values}; \lref{branch}; \lref{input-register-addresses}; \lref{output-register-addresses}; \lref{tuple-register-read};
 \lref{initial-transfers}; \lref{row-transfers}; \lref{conditional-transfers}; \lref{block-domain}; \lref{first-block};
 \lref{row-initialization}; \lref{level-test}; \lref{sample-block}; \lref{update-block}; \lref{output-blocks}; \lref{terminal-block};
 \lref{trace-step};
 the fact that for all $\omega\in\Omega$ it holds that $P\hsparen{0,\omega}=1$ and $Z\hsparen{0,\omega}=0$;
 the assumption that $q\in\hsparen{0,1/2}$; the assumption that $\mathcal R\in\N$;
}{that for all $\nu\in\N_0$, $\omega\in\Omega$ it holds that
\begin{equation}\llabel{admissible-trace}
 \hsparen{\omega,Z\hsparen{\nu,\omega}}\in\mathscr H_{P\hsparen{\nu,\omega}}\dott
\end{equation}}
\argument{\lref{oracle-values}; \lref{branch}; \lref{initial-transfers}; \lref{row-transfers}; \lref{conditional-transfers};
 \lref{first-block}; \lref{row-initialization}; \lref{level-test}; \lref{sample-block}; \lref{update-block};
 \lref{output-blocks}; \lref{terminal-block}; \lref{trace-step}; \lref{admissible-trace};
 the fact that for all $\omega\in\Omega$ it holds that $P\hsparen{0,\omega}=1$ and $Z\hsparen{0,\omega}=0$;
 the fact that for all $j\in\N_0$ it holds that $\sum_{\ell=1}^j2^{\ell-1}=2^j-1$;
}{that for all $i\in\hsset{1,2,\ldots,\mathcal R}$, $j\in\N_0$, $\omega\in\Omega$ with $j=\mathcal J_i\hsparen{\omega}$ it holds that
\begin{equation}\llabel{block-visits}
 \textstyle\sum_{\nu=0}^{\infty}
 \hsparen[\big]{\mathbf1_{\hsset{\hsparen{i,1}}}\hsparen{P\hsparen{\nu,\omega}},
 \mathbf1_{\hsset{\hsparen{i,2}}}\hsparen{P\hsparen{\nu,\omega}},\ldots,
 \mathbf1_{\hsset{\hsparen{i,6}}}\hsparen{P\hsparen{\nu,\omega}}}
 =\hsparen{1,j+1,j,2^j-1,j,1}\dott
\end{equation}}
\argument{\lref{first-block}; \lref{row-initialization}; \lref{level-test}; \lref{sample-block}; \lref{update-block};
 \lref{output-blocks}; \lref{terminal-block}; \lref{trace-step};
 the fact that for all $\omega\in\Omega$ it holds that $P\hsparen{0,\omega}=1$ and $Z\hsparen{0,\omega}=0$;
}{that for all $\nu\in\N$, $\omega\in\Omega$ it holds that
\begin{equation}\llabel{trace-constants}
 x_{\hsparen{\gamma_0,\gamma_1,\gamma_2,\gamma_3,\gamma_4}}\hsparen{Z\hsparen{\nu,\omega}}
 =\hsparen{0,1,2,q,\mathcal R}
 \qquad\text{and}\qquad x_f\hsparen{Z\hsparen{\nu,\omega}}=0\dott
\end{equation}}
\argument{\lref{oracle-values}; \lref{input-register-addresses}; \lref{output-register-addresses}; \lref{tuple-register-read}; \lref{initial-transfers};
 \lref{row-transfers}; \lref{conditional-transfers}; \lref{block-domain}; \lref{first-block}; \lref{row-initialization};
 \lref{level-test}; \lref{sample-block}; \lref{update-block}; \lref{output-blocks}; \lref{terminal-block}; \lref{block-order};
 \lref{initial-prefixes}; \lref{row-start-prefixes}; \lref{test-prefixes}; \lref{sample-prefixes}; \lref{update-prefixes};
 \lref{output-prefixes}; \lref{prefix-lengths}; \lref{instruction-address}; \lref{jump-code}; \lref{scalar-code};
 \lref{trace-step}; \lref{admissible-trace}; \lref{block-visits}; \lref{trace-constants};
 the assumption that $q\in\hsparen{0,1/2}$;
}{that $\mathcal A\in\programspace\hsparen[\big]{\Omega,\hsparen{k_\alpha,l_\alpha,U_\alpha,\mathsf F_\alpha,c_\alpha}_{\alpha\in I},\mathfrak d}$\dott}
In the following for every $i\in\hsset{1,2,\ldots,\mathcal R}$ let $\mathcal K_i\colon\Omega\to\N_0$ and $\mathfrak K_i\colon\Omega\to\N_0$ satisfy for all $\omega\in\Omega$ that
\begin{equation}\llabel{count-definition}
 \mathcal K_i\hsparen{\omega}=\programcalls\hsparen{\mathcal A,\hsset{\hsparen{1,\hsparen{1,i}}},\omega}
 \qquad\text{and}\qquad
 \mathfrak K_i\hsparen{\omega}=\programcalls\hsparen{\mathcal A,\hsset{\hsparen{1,\hsparen{2,i}}},\omega}\ifnocf.
\end{equation}
\cfload[.]
In the following let $A\colon\N_0\to\hsclosedopen{0,\infty}$ satisfy for all $j\in\N_0$ that
\begin{equation}\llabel{row-charge}
 A\hsparen{j}=1+\hsparen{d+2}\hsparen{2^j-1}+\hsparen{3d+5\mathfrak d+4}j
\end{equation}
and let $\mathcal W\colon\Omega\to\hsbrackets{0,\infty}$ and $\mathcal T\colon\Omega\to\hsbrackets{0,\infty}$ satisfy
\begin{equation}\llabel{cost-decomposition}
 \textstyle\mathcal W=\mathfrak C+\mathfrak d\hsparen{\mathcal R+1}+\sum_{i=1}^{\mathcal R}A\circ\mathcal J_i
 \qquad\text{and}\qquad \mathcal T=\mathcal W+\mathcal O\ifnocf.
\end{equation}
\cfload[.]
\startnewargseq
\argument{\lref{row-start-prefixes}; \lref{sample-prefixes}; \lref{update-prefixes}; \lref{scalar-code}; \lref{block-visits};
 \lref{count-definition};
}{that for all $i\in\hsset{1,2,\ldots,\mathcal R}$ it holds that
\begin{equation}\llabel{level-counts}
 \mathcal K_i=2^{\mathcal J_i}
 \qquad\text{and}\qquad \mathfrak K_i=1+2\mathcal J_i\dott
\end{equation}}
\argument{\lref{level-counts};
}{\lref{pathwise}\dott}
\startnewargseq
\argument{\lref{base}; \lref{block-means}; \lref{update}; \lref{oracle-values}; \lref{initial-transfers};
 \lref{row-transfers}; \lref{conditional-transfers}; \lref{first-block}; \lref{row-initialization}; \lref{level-test};
 \lref{sample-block}; \lref{update-block}; \lref{trace-step}; \lref{block-visits};
}{that for all $i\in\hsset{1,2,\ldots,\mathcal R}$, $\ell,\nu\in\N_0$, $\omega\in\Omega$, $y\in\R^M$ with
$\ell\le\mathcal J_i\hsparen{\omega}$, $P\hsparen{\nu,\omega}=\hsparen{i,2}$, $y=Z\hsparen{\nu,\omega}$, and
$\sum_{j=0}^{\nu}\mathbf1_{\hsset{\hsparen{i,2}}}\hsparen{P\hsparen{j,\omega}}=\ell+1$ it holds that
\begin{equation}\llabel{register-values}
 \begin{split}
 &\hsparen{x_r\hsparen{y},x_m\hsparen{y},x_n\hsparen{y},x_w\hsparen{y},
 x_{\mathsf U}\hsparen{y},x_{\mathsf H}\hsparen{y},x_{\mathsf S}\hsparen{y}}\\
 &\quad=\hsparen[\big]{\mathcal J_i\hsparen{\omega}-\ell,2^\ell,2^\ell,q^{-\ell},
 u_{\ell,i}\hsparen{\omega},
 h_{\ell,i}\hsparen{\omega},S_{\ell,i}\hsparen{\omega}}\dott
 \end{split}
\end{equation}}
\argument{\lref{branch}; \lref{initial-transfers}; \lref{row-transfers}; \lref{conditional-transfers}; \lref{first-block};
 \lref{level-test}; \lref{trace-step}; \lref{block-visits}; \lref{register-values};
}{that \llabel{row-exit-value}for all $i\in\hsset{1,2,\ldots,\mathcal R}$, $\nu\in\N_0$, $\omega\in\Omega$ with
$P\hsparen{\nu,\omega}=\hsparen{i,6}$ it holds that
$x_{\mathsf S}\hsparen{Z\hsparen{\nu,\omega}}=S_{\mathcal J_i\hsparen{\omega},i}\hsparen{\omega}$\dott}
\argument{\lref{average}; \lref{initial-transfers}; \lref{row-transfers}; \lref{conditional-transfers}; \lref{first-block};
 \lref{output-blocks}; \lref{terminal-block}; \lref{trace-step}; \lref{block-visits}; \lref{row-exit-value};
}{that for all $\omega\in\Omega$ it holds that
\begin{equation}\llabel{output-identity}
 \programoutput\hsparen{\mathcal A,\omega}=Y\hsparen{\omega}\dott
\end{equation}}
\argument{\lref{base}; \lref{block-means}; \lref{oracle-values}; \lref{level-cost}; \lref{samples-and-evaluations};
 \lref{initial-transfers}; \lref{row-transfers}; \lref{conditional-transfers}; \lref{first-block}; \lref{row-initialization};
 \lref{sample-block}; \lref{update-block}; \lref{block-visits}; \lref{register-values};
}{that for all $\omega\in\Omega$ it holds that
\begin{equation}\llabel{query-charges}
 \programcost\hsparen{\mathcal A,\hsset{\hsparen{1,0}},\omega}=\mathfrak C\hsparen{\omega}
 \qquad\text{and}\qquad
 \programcost\hsparen{\mathcal A,\Lambda\backslash\hsset{0,\hsparen{1,0}},\omega}\le\mathcal O\hsparen{\omega}\dott
\end{equation}}
In the following let $\beta\colon J\to\N_0$ satisfy for all $p\in J$ that
$\beta\hsparen{p}=\sum_{k=0}^{s_p}\mathbf1_{\hsset{2,3,4,5,6}}\hsparen{\coord{\tau_{\lambda\hsparen{p}+k}}{1}}$.
\startnewargseq
\argument{\lref{initial-transfers}; \lref{row-transfers}; \lref{conditional-transfers}; \lref{first-block}; \lref{row-initialization};
 \lref{level-test}; \lref{sample-block}; \lref{update-block}; \lref{output-blocks}; \lref{terminal-block}; \lref{block-order};
 \lref{initial-prefixes}; \lref{row-start-prefixes}; \lref{test-prefixes}; \lref{sample-prefixes}; \lref{update-prefixes};
 \lref{output-prefixes}; \lref{prefix-lengths}; \lref{instruction-address}; \lref{jump-code}; \lref{scalar-code};
}{that \llabel{block-charges}for all $i\in\hsset{1,2,\ldots,\mathcal R}$ it holds that
$\beta\hsparen{1}=0$, $\beta\hsparen{\mathcal R+1,1}=\mathfrak d$, and
$\hsparen{\beta\hsparen{i,1},\beta\hsparen{i,2},\ldots,\beta\hsparen{i,6}}=\hsparen{0,1,1,d+2,3d+5\mathfrak d+2,\mathfrak d}$\dott}
\argument{\lref{initial-transfers}; \lref{row-transfers}; \lref{conditional-transfers}; \lref{first-block}; \lref{output-blocks}; \lref{terminal-block};
 \lref{jump-code}; \lref{scalar-code}; \lref{block-visits}; \lref{row-charge}; \lref{block-charges};
 the fact that for all $j\in\N_0$ it holds that
 $\hsparen{j+1}+j+\hsparen{d+2}\hsparen{2^j-1}+\hsparen{3d+5\mathfrak d+2}j=A\hsparen{j}$;
}{that for all $\omega\in\Omega$ it holds that
\begin{equation}\llabel{arithmetic-charge}
 \textstyle\programcost\hsparen{\mathcal A,\hsset{0},\omega}
 =\mathfrak d\hsparen{\mathcal R+1}+\sum_{i=1}^{\mathcal R}A\hsparen{\mathcal J_i\hsparen{\omega}}\dott
\end{equation}}
\argument{\lref{count-definition}; \lref{cost-decomposition}; \lref{output-identity}; \lref{query-charges}; \lref{arithmetic-charge};
 the fact that for all $E,F\in\mathcal P\hsparen{\Lambda}$, $\omega\in\Omega$ with $E\cap F=\emptyset$ it holds that
 $\programcost\hsparen{\mathcal A,E\cup F,\omega}=\programcost\hsparen{\mathcal A,E,\omega}+\programcost\hsparen{\mathcal A,F,\omega}$;
}{\lref{computation}\dott}
\startnewargseq
\argument{\lref{row-charge}; \lref{cost-decomposition};
 the assumption that $\mathfrak C$ and $\mathcal O$ are measurable;
 the fact that for all $i\in\hsset{1,2,\ldots,\mathcal R}$ it holds that $\mathcal J_i$ is measurable;
}{that $\mathcal W$ and $\mathcal T$ are measurable\dott}
\argument{\lref{level-law}; \lref{level-counts};
 the fact that for all $i\in\hsset{1,2,\ldots,\mathcal R}$ it holds that
 $\hsparen{\mathcal J_i}_*\hsparen{\Prob}=\hsparen{\mathcal J_1}_*\hsparen{\Prob}$;
 the assumption that $q\in\hsparen{0,1/2}$; Tonelli's theorem; 
}{that for all $i\in\hsset{1,2,\ldots,\mathcal R}$ it holds that
\begin{equation}\llabel{input-mean-count}
 \textstyle\E\hsbrackets{\mathcal K_i}=\hsparen{1-q}\sum_{j=0}^\infty\hsparen{2q}^j=\frac{1-q}{1-2q}
\end{equation}
\begin{equation}\llabel{coefficient-mean-count}
 \text{and}\qquad\textstyle\E\hsbrackets{\mathfrak K_i}
 =1+2\sum_{j=1}^\infty\Prob\hsparen{\mathcal J_i\ge j}
 =1+2\sum_{j=1}^\infty q^j=\frac{1+q}{1-q}\dott
\end{equation}}
\argument{\lref{total-counts}; \lref{level-counts}; \lref{input-mean-count}; \lref{coefficient-mean-count};
}{\lref{counts}\dott}
\startnewargseq
\argument{\lref{level-cost}; \lref{row-charge}; \lref{cost-decomposition};
 the fact that for all $j\in\N_0$ it holds that
 $A\hsparen{j}+8\hsparen{j+1}\le128\hsbrackets{d2^j+\hsparen{d+\mathfrak d+1}\hsparen{j+1}}$;
 the fact that $\mathcal R+1\le2\mathcal R$;
}{\lref{arithmetic}\dott}
\startnewargseq
\argument{\lref{total-counts}; \cref{prop:sample:sum-work.arithmetic} in \cref{prop:sample:sum-work};
}{that
\begin{equation}\llabel{cost-in-counts}
 \mathcal W\le128\hsbrackets{\mathfrak d\mathcal R+d\mathcal M+\hsparen{d+\mathfrak d+1}\mathfrak N}\dott
\end{equation}}
\argument{\lref{cost-decomposition};
}{that
\begin{equation}\llabel{conditional-sum}
 \Prob\hsparen[\big]{\E\hsbrackets{\mathcal T\mid\mathcal G}
 =\E\hsbrackets{\mathcal W\mid\mathcal G}+\E\hsbrackets{\mathcal O\mid\mathcal G}}=1\dott
\end{equation}}
\argument{\lref{conditional-sum};
 the tower property of conditional expectation;
}{that for all $W_1,W_2\in\hsclosedopen{0,\infty}$ with
$\Prob\hsparen[\big]{\E\hsbrackets{\mathcal O\mid\mathcal G}\le W_1\mathcal M+W_2\mathfrak N}=1$ it holds that
\begin{equation}\llabel{expected-cost}
 \E\hsbrackets{\mathcal T}\le\E\hsbrackets{\mathcal W}+W_1\E\hsbrackets{\mathcal M}+W_2\E\hsbrackets{\mathfrak N}\dott
\end{equation}}
\argument{\cref{prop:sample:sum-work.counts} in \cref{prop:sample:sum-work}; \lref{cost-in-counts}; \lref{expected-cost};
}{\lref{work}\dott}
\startnewargseq
\argument{the assumption that $\hsparen{\mathcal J_1,\mathcal J_2,\ldots,\mathcal J_{\mathcal R}}$ and
 $\hsparen{\mathcal Z_{i,j}}_{\hsparen{i,j}\in\hsset{1,2,\ldots,\mathcal R}\times\N}$ are independent;
 the assumption that $\mathcal G=\sigma\hsparen{\mathcal J_1,\mathcal J_2,\ldots,\mathcal J_{\mathcal R}}$;
}{\lref{scheduling}\dott}
\startnewargseq
\argument{\lref{conditional-sum};
}{\lref{conditional}\dott}
\end{aproof}

\begin{athm}{lemma}{lem:sample:sum-observer}
Assume \cref{set:sample:antithetic}, let $n\in\N$, $j\in\hsset{1,2,\ldots,n}$,
$\theta\in\hsparen{0,1}$,
$A,\mathfrak A,K,M\in\hsclosedopen{0,\infty}$,
assume $q\in\mathbb Q\cap\hsbrackets{2^{-1}-\hsparen{16n}^{-1}\theta,2^{-1}-\hsparen{32n}^{-1}\theta}$,
assume that $X$ is integrable,
assume $\LpNorm{X-\E\hsbrackets{X}}_{L^{2-\theta\hsparen{j-1}/n}\hsparen{\Prob;\R^d}}\le M$,
let $H\in C\hsparen{\R^d,\R^{\mathfrak d}}$ satisfy for all $x,y\in\R^d$ that
$\E\hsbrackets{\mathcal H\hsparen{x,\xi_1}}=H\hsparen{x}$,
$\hsabs{H\hsparen{x}}\le A$,
$\LpNorm{\mathcal H\hsparen{x,\xi_1}}_{L^2\hsparen{\Prob;\R^{\mathfrak d}}}\le\mathfrak A$, and
\begin{equation}\llabel{observer}
 \LpNorm{\mathcal H\hsparen{x,\xi_1}-\mathcal H\hsparen{y,\xi_1}}_{L^2\hsparen{\Prob;\R^{\mathfrak d}}}
 \le K\hsabs{x-y},
\end{equation}
let $\mathscr A,\tau\in\hsparen{0,\infty}$ satisfy
\begin{equation}\llabel{eq:sample:sum-observer-bound-components}
 \mathscr A=\max\hsset{1,A,\mathfrak A}
 \qquad\text{and}\qquad
 \tau=\frac{\theta\ln2}{2n-\theta\hsparen{j-1}}
 +\hsparen[\bigg]{1-\frac{\theta j}{n}}\ln\hsparen{2q},
\end{equation}
let $\mathbf{B}\in\hsparen{0,\infty}$ satisfy
\begin{equation}\llabel{eq:sample:sum-observer-bound}
 \mathbf{B}=\frac{2\mathscr A+8K\max\hsset{1,M}}
 {1-\hsparen{q e^\tau}^{n/\hsparen{2n-\theta j}}}
 \hsparen[\bigg]{\frac{\hsparen{1-q}e^{2\tau}}{\tau}}^{n/\hsparen{2n-\theta j}},
\end{equation}
let $\mathcal R\in\N$, $\mathbf{c}\in\R$ satisfy
\begin{equation}\llabel{normalization}
 \mathcal R=\max\hsset[\bigg]{1,\hsceil[\bigg]{\hsparen[\bigg]{\frac{2\mathbf{B}}{\mathscr A}}^{1+n/\hsparen{n-\theta j}}}}
 \qquad\text{and}\qquad
 \mathbf{c}=\hsbrackets[\bigg]{\frac{10^6}{\theta}
 \hsparen[\bigg]{1+\frac{K\max\hsset{1,M}}{\mathscr A}}}^{4/(1-\theta)},
\end{equation}
let $\mathsf S_i\colon\Omega\to\R^{\mathfrak d}$, $i\in\hsset{1,2,\ldots,\mathcal R}$,
be \iid\ \RVs\ with
\begin{equation}\llabel{nested-output}
 \mathsf S_1=\mathcal H\hsparen{\mathcal Z_{1,1},\xi_1}
 +\sum_{\ell=1}^{\mathcal J_1}q^{-\ell}\Delta_{\ell,1},
\end{equation}
let $Y\colon\Omega\to\R^{\mathfrak d}$ satisfy
\begin{equation}\llabel{average}
 Y=\frac{1}{\mathcal R}\sum_{i=1}^{\mathcal R}\mathsf S_i,
\end{equation}
let $\mathcal C\colon\Omega\to\hsbrackets{0,\infty}$ be measurable,
let $\mathbf\Omega=\Omega^{\mathcal R}\times\hsparen{0,1}^{\mathcal R}$,
let $\mathbf S=\mathcal S^{\otimes\mathcal R}\otimes\mathcal B\hsparen{\hsparen{0,1}^{\mathcal R}}$,
let $\mathbf Q\colon\mathbf S\to\hsbrackets{0,1}$ satisfy for all $B\in\mathbf S$ that
\begin{equation}\llabel{sampling-measure}
 \mathbf Q\hsparen{B}
 =\int_{\Omega^{\mathcal R}}\int_{\hsparen{0,1}^{\mathcal R}}
 \mathbf1_B\hsparen{\omega,z}\dd z\,\Prob^{\otimes\mathcal R}\hsparen{\dd\omega},
\end{equation}
let $I=\hsset{0}\cup\hsparen{\hsset{1,2,3}\times\hsset{1,2,\ldots,\mathcal R}}$,
let $\mathbb{T}_0,\mathbb{T}_1,\mathbb{T}_2,\mathbb{T}_3\in\mathcal P\hsparen{\hsset{0}\cup\hsparen{\hsset{1}\times I}}$ satisfy for all $a\in\hsset{1,2,3}$ that
\begin{equation}\llabel{charge-sets}
 \mathbb{T}_0=\hsset{0,\hsparen{1,0}}
 \qquad\text{and}\qquad
 \mathbb{T}_a=\hsset{1}\times\hsparen{\hsset{a}\times\hsset{1,2,\ldots,\mathcal R}},
\end{equation}
for every $\alpha\in I$ let $k_\alpha\in\N_0$, $l_\alpha\in\N$ and let $U_\alpha$ be a set,
assume for all $i\in\hsset{1,2,\ldots,\mathcal R}$ that
\begin{equation}\llabel{oracle-domains}
 \begin{gathered}
 \hsparen{k_0,l_0,U_0}=\hsparen{0,\mathcal R,\hsset{\varnothing}},\qquad
 \hsparen{k_{\hsparen{1,i}},l_{\hsparen{1,i}},U_{\hsparen{1,i}}}=\hsparen{1,d,\N},\\
 \hsparen{k_{\hsparen{2,i}},l_{\hsparen{2,i}},U_{\hsparen{2,i}}}=\hsparen{d,\mathfrak d,\R^d},
 \qquad\text{and}\qquad
 \hsparen{k_{\hsparen{3,i}},l_{\hsparen{3,i}},U_{\hsparen{3,i}}}=\hsparen{0,1,\hsset{\varnothing}},
 \end{gathered}
\end{equation}
for every $\alpha\in I$ let $F_\alpha\colon\mathbf\Omega\times U_\alpha\to\R^{l_\alpha}$
and $c_\alpha\colon\mathbf\Omega\times U_\alpha\to\hsbrackets{0,\infty}$ be functions,
and assume for all $i\in\hsset{1,2,\ldots,\mathcal R}$, $k\in\N$,
$\omega=\hsparen{\omega_1,\ldots,\omega_{\mathcal R}}\in\Omega^{\mathcal R}$,
$z=\hsparen{z_1,\ldots,z_{\mathcal R}}\in\hsparen{0,1}^{\mathcal R}$, $x\in\R^d$ that
\begin{equation}\llabel{sampling-oracles}
 \begin{gathered}
 \coord{F_0\hsparen{\hsparen{\omega,z},\varnothing}}{i}
 =\min\hsset{m\in\N_0\colon z_i>q^{m+1}},\qquad
 F_{\hsparen{1,i}}\hsparen{\hsparen{\omega,z},k}=\mathcal Z_{1,k}\hsparen{\omega_i},\\
 F_{\hsparen{2,i}}\hsparen{\hsparen{\omega,z},x}=\mathcal H\hsparen{x,\xi_1\hsparen{\omega_i}},\qquad
 F_{\hsparen{3,i}}\hsparen{\hsparen{\omega,z},\varnothing}=0,
 \end{gathered}
\end{equation}
\begin{equation}\llabel{sampling-charges}
 \begin{gathered}
 c_0\hsparen{\hsparen{\omega,z},\varnothing}
 =8\sum_{a=1}^{\mathcal R}\hsparen{\coord{F_0\hsparen{\hsparen{\omega,z},\varnothing}}{a}+1},\\
 c_{\hsparen{1,i}}\hsparen{\hsparen{\omega,z},k}
 =c_{\hsparen{2,i}}\hsparen{\hsparen{\omega,z},x}=\infty,
 \qquad\text{and}\qquad
 c_{\hsparen{3,i}}\hsparen{\hsparen{\omega,z},\varnothing}=\mathcal C\hsparen{\omega_i}\ifnocf.
 \end{gathered}
\end{equation}
\cfload[.]
Then there exist
$\mathbf A\in\programspace\hsparen[\big]{\mathbf\Omega,\hsparen{k_\alpha,l_\alpha,U_\alpha,F_\alpha,c_\alpha}_{\alpha\in I},\mathfrak d}$,
a measurable $\mathbf Y\colon\mathbf\Omega\to\R^{\mathfrak d}$,
a measurable $\mathcal M\colon\mathbf\Omega\to\N_0$,
a measurable $\mathfrak N\colon\mathbf\Omega\to\N_0$,
a measurable $\mathcal W\colon\mathbf\Omega\to\hsbrackets{0,\infty}$,
and a measurable $\mathcal T\colon\mathbf\Omega\to\hsbrackets{0,\infty}$
such that
\begin{enumerate}[label=(\roman*)]
\item\llabel{law} it holds that $\mathbf Y_*\hsparen{\mathbf Q}=Y_*\hsparen{\Prob}$,
\item\llabel{computation} it holds for all $\omega=\hsparen{\omega_1,\ldots,\omega_{\mathcal R}}\in\Omega^{\mathcal R}$,
$z=\hsparen{z_1,\ldots,z_{\mathcal R}}\in\hsparen{0,1}^{\mathcal R}$,
$\eta\in\mathbf\Omega$ with $\eta=\hsparen{\omega,z}$ that
$\programoutput\hsparen{\mathbf A,\eta}=\mathbf Y\hsparen{\eta}$,
$\programcalls\hsparen{\mathbf A,\mathbb{T}_1,\eta}=\mathcal M\hsparen{\eta}$,
$\programcalls\hsparen{\mathbf A,\mathbb{T}_2,\eta}=\mathfrak N\hsparen{\eta}$,
$\programcost\hsparen{\mathbf A,\mathbb{T}_0,\eta}\le\mathcal W\hsparen{\eta}$,
$\programcost\hsparen{\mathbf A,\mathbb{T}_0\cup\mathbb{T}_3,\eta}\le\mathcal T\hsparen{\eta}$,
$\mathcal T\hsparen{\omega,z}
=\mathcal W\hsparen{\omega,z}+\sum_{i=1}^{\mathcal R}\mathcal C\hsparen{\omega_i}$, and
\begin{equation}\llabel{sampled-output}
 \mathbf Y\hsparen{\omega,z}
 =\frac1{\mathcal R}\sum_{i=1}^{\mathcal R}
 \hsbrackets[\bigg]{\mathcal H\hsparen{\mathcal Z_{1,1}\hsparen{\omega_i},\xi_1\hsparen{\omega_i}}
 +\sum_{\ell=1}^{\coord{F_0\hsparen{\hsparen{\omega,z},\varnothing}}{i}}
 q^{-\ell}\Delta_{\ell,1}\hsparen{\omega_i}},
\end{equation}
\item\llabel{replica} it holds that $\E\hsbrackets{\mathsf S_1}=H\hsparen{\E\hsbrackets{X}}$ and
$\LpNorm{\mathsf S_1-H\hsparen{\E\hsbrackets{X}}}_{L^{2-\theta j/n}\hsparen{\Prob;\R^{\mathfrak d}}}\le \mathbf{B}$,
\item\llabel{output} it holds that $\E\hsbrackets{Y}=H\hsparen{\E\hsbrackets{X}}$ and
$\LpNorm{Y}_{L^{2-\theta j/n}\hsparen{\Prob;\R^{\mathfrak d}}}\le2\mathscr A$, and
\item\llabel{bounds} it holds that
$\mathcal R\le\mathbf{c}n^{n/\hsparen{n-\theta j}}$,
$\E_{\mathbf Q}\hsbrackets{\mathcal M}\le\mathbf{c}n^{1+n/\hsparen{n-\theta j}}$, and
$\E_{\mathbf Q}\hsbrackets{\mathfrak N}\le\mathbf{c}n^{n/\hsparen{n-\theta j}}$.
\end{enumerate}
\cfout
\end{athm}
\begin{aproof}
Throughout this proof let $r,p,\nu,\varrho,\delta,\mathbf{D}\in\R$ satisfy
\begin{equation}\llabel{parameters}
 \begin{gathered}
 r=2-\frac{\theta\hsparen{j-1}}{n},\qquad
 p=2-\frac{\theta j}{n},\qquad
 \nu=1-\frac1r,\qquad
 \varrho=\frac{p}{p-1},\\
 \delta=p\nu+\frac{\hsparen{p-1}\ln q}{\ln2}
 \qquad\text{and}\qquad
 \mathbf{D}=2\mathscr A+8K\max\hsset{1,M},
 \end{gathered}
\end{equation}
for every $i\in\hsset{1,2,\ldots,\mathcal R}$ let
$\mathbf{J}_i\colon\mathbf\Omega\to\N_0$,
$\boldsymbol{\xi}_i\colon\mathbf\Omega\to\Xi$, and
$\mathbf{H}_i\colon\R^d\times\mathbf\Omega\to\R^{\mathfrak d}$
satisfy for all $x\in\R^d$,
$\omega=\hsparen{\omega_1,\ldots,\omega_{\mathcal R}}\in\Omega^{\mathcal R}$,
$z=\hsparen{z_1,\ldots,z_{\mathcal R}}\in\hsparen{0,1}^{\mathcal R}$ that
\begin{equation}\llabel{copied-inputs}
 \mathbf{J}_i\hsparen{\omega,z}=\coord{F_0\hsparen{\hsparen{\omega,z},\varnothing}}{i},\qquad
 \boldsymbol{\xi}_i\hsparen{\omega,z}=\xi_1\hsparen{\omega_i},
 \qquad\text{and}\qquad
 \mathbf{H}_i\hsparen{x,\hsparen{\omega,z}}=\mathcal H\hsparen{x,\xi_1\hsparen{\omega_i}},
\end{equation}
for every $i\in\hsset{1,2,\ldots,\mathcal R}$, $k\in\N$ let
$\mathbf{Z}_{i,k}\colon\mathbf\Omega\to\R^d$
satisfy for all $\omega=\hsparen{\omega_1,\ldots,\omega_{\mathcal R}}\in\Omega^{\mathcal R}$,
$z\in\hsparen{0,1}^{\mathcal R}$ that
\begin{equation}\llabel{copied-samples}
 \mathbf{Z}_{i,k}\hsparen{\omega,z}=\mathcal Z_{1,k}\hsparen{\omega_i},
\end{equation}
for every $\ell\in\N_0$, $i\in\hsset{1,2,\ldots,\mathcal R}$ let
$\mathbf{u}_{\ell,i}\colon\mathbf\Omega\to\R^d$,
$\mathbf{h}_{\ell,i}\colon\mathbf\Omega\to\R^{\mathfrak d}$, and
$\mathbf{s}_{\ell,i}\colon\mathbf\Omega\to\R^{\mathfrak d}$
satisfy for all $\omega=\hsparen{\omega_1,\ldots,\omega_{\mathcal R}}\in\Omega^{\mathcal R}$,
$z\in\hsparen{0,1}^{\mathcal R}$ that
\begin{equation}\llabel{copied-sums}
 \begin{gathered}
 \mathbf{u}_{\ell,i}\hsparen{\omega,z}=u_{\ell+1,1}\hsparen{\omega_i},\qquad
 \mathbf{h}_{\ell,i}\hsparen{\omega,z}
 =\mathcal H\hsparen{u_{\ell+1,1}\hsparen{\omega_i},\xi_1\hsparen{\omega_i}},\\
 \text{and}\qquad
 \mathbf{s}_{\ell,i}\hsparen{\omega,z}
 =\mathcal H\hsparen{\mathcal Z_{1,1}\hsparen{\omega_i},\xi_1\hsparen{\omega_i}}+\sum_{a=1}^{\ell}q^{-a}\Delta_{a,1}\hsparen{\omega_i},
 \end{gathered}
\end{equation}
for every $\ell\in\N$, $i\in\hsset{1,2,\ldots,\mathcal R}$ let
$\mathbf{v}_{\ell,i}\colon\mathbf\Omega\to\R^d$
satisfy for all $\omega=\hsparen{\omega_1,\ldots,\omega_{\mathcal R}}\in\Omega^{\mathcal R}$,
$z\in\hsparen{0,1}^{\mathcal R}$ that
\begin{equation}\llabel{copied-means}
 \mathbf{v}_{\ell,i}\hsparen{\omega,z}=v_{\ell,1}\hsparen{\omega_i},
\end{equation}
let $\mathbf Y\colon\mathbf\Omega\to\R^{\mathfrak d}$ satisfy
\begin{equation}\llabel{copied-average}
 \mathbf Y=\frac{1}{\mathcal R}\sum_{i=1}^{\mathcal R}
 \mathbf{s}_{\mathbf{J}_i,i},
\end{equation}
and let $\mathcal M\colon\mathbf\Omega\to\N_0$,
$\mathfrak N\colon\mathbf\Omega\to\N_0$,
$\mathbf{C}\colon\mathbf\Omega\to\hsclosedopen{0,\infty}$, and
$\mathbf{O}\colon\mathbf\Omega\to\hsbrackets{0,\infty}$
satisfy
\begin{equation}\llabel{copied-counts}
 \begin{gathered}
 \mathcal M=\sum_{i=1}^{\mathcal R}2^{\mathbf{J}_i},\qquad
 \mathfrak N=\sum_{i=1}^{\mathcal R}\hsparen{1+2\mathbf{J}_i},
 \qquad\mathbf{C}=8\sum_{i=1}^{\mathcal R}\hsparen{\mathbf{J}_i+1},
 \qquad\text{and}\qquad
 \mathbf{O}=\infty\ifnocf.
 \end{gathered}
\end{equation}
\cfload[.]
\startnewargseq
\argument{\lref{eq:sample:sum-observer-bound-components}; \lref{parameters};
 the assumption that $n\in\N$ and $j\in\hsset{1,2,\ldots,n}$;
 the assumption that $\theta\in\hsparen{0,1}$;
 the assumption that $2^{-1}-\hsparen{16n}^{-1}\theta\le q\le2^{-1}-\hsparen{32n}^{-1}\theta$;
 the fact that for all $x\in\hsbrackets{0,1/2}$ it holds that $\ln\hsparen{1-x}\ge-2x\ln2$;
}{that
\begin{equation}\llabel{exponent-relations}
 \begin{gathered}
 \textstyle q\in\hsparen[\big]{0,\frac{1}{2}},\qquad 1<2-\theta\le p<r\le2,\qquad
 \nu=1-\frac1r\in\hsopenclosed[\big]{0,\frac{1}{2}},\qquad
 q2^\nu<2^{-1/2},\\
 \frac{\theta}{4n}\le
 \delta=\frac{r-p}{r}+\frac{\hsparen{p-1}\ln\hsparen{2q}}{\ln2}
 \le\frac{\theta}{n},\qquad
 0<\frac{\theta\ln2}{4n}\le\tau=\delta\ln2\le\ln2,\\
 q2^\nu=\hsparen{q e^\tau}^{1/p}
 \qquad\text{and}\qquad
 q^{1-p}2^{-p\nu}=e^{-\tau}\dott
 \end{gathered}
\end{equation}}
\argument{\lref{eq:sample:sum-observer-bound}; \lref{parameters}; \lref{exponent-relations};
}{that
\begin{equation}\llabel{moment-constant}
 \mathbf{B}=\frac{\mathbf{D}}{1-q2^\nu}
 \hsparen[\bigg]{\frac{\hsparen{1-q}e^{2\tau}}{\tau}}^{1/p}\dott
\end{equation}}
\argument{\lref{observer}; Jensen's inequality;
}{that for all $x,y\in\R^d$ it holds that
\begin{equation}\llabel{mean-lipschitz}
 \hsabs{H\hsparen{x}-H\hsparen{y}}\le K\hsabs{x-y}\dott
\end{equation}}
\argument{\cref{set:sample:antithetic.half-means}; \lref{exponent-relations};
 the assumption that $\mathcal Z_{1,k}$, $k\in\N$, are \iid;
 the assumption that $\hsparen{\mathcal Z_{1,1}}_*\hsparen{\Prob}=X_*\hsparen{\Prob}$;
 the assumption that $\LpNorm{X-\E\hsbrackets{X}}_{L^r\hsparen{\Prob;\R^d}}\le M$;
 \cref{lem:sample:mean} (applied for every $\ell\in\N$, $b\in\hsset{0,1}$ with
 $p\curvearrowleft r$, $m\curvearrowleft2^{\ell-1}$, $\mathcal E\curvearrowleft\R^d$,
 $\hsparen{\mathcal Z_i}_{i\in\hsset{1,2,\ldots,m}}\curvearrowleft
 \hsparen{\mathcal Z_{1,b2^{\ell-1}+i}-\E\hsbrackets{X}}_{i\in\hsset{1,2,\ldots,2^{\ell-1}}}$
 in the notation of \cref{lem:sample:mean});
}{that for all $\ell\in\N$ it holds that
\begin{equation}\llabel{mean-error}
 \max\hsset{\LpNorm{u_{\ell,1}-\E\hsbrackets{X}}_{L^r\hsparen{\Prob;\R^d}},
 \LpNorm{v_{\ell,1}-\E\hsbrackets{X}}_{L^r\hsparen{\Prob;\R^d}}}
 \le2M2^{-\nu\hsparen{\ell-1}}\dott
\end{equation}}
\argument{\cref{set:sample:antithetic.half-means}; \cref{set:sample:antithetic.positive-increment};
 \lref{observer}; \lref{eq:sample:sum-observer-bound-components}; \lref{nested-output}; \lref{exponent-relations};
 \lref{mean-error};
 the assumption that $\mathcal J_1$, $\xi_1$, and $\hsparen{\mathcal Z_{1,1},\mathcal Z_{1,2},\ldots}$ are independent;
 Fubini's theorem; Jensen's inequality; the triangle inequality;
}{that for all $\ell\in\N$ it holds that
\begin{equation}\llabel{eq:observer-error}
 \LpNorm{\Delta_{\ell,1}}_{L^r\hsparen{\Prob;\R^{\mathfrak d}}}
 \le\frac{K}2\LpNorm{u_{\ell,1}-v_{\ell,1}}_{L^r\hsparen{\Prob;\R^d}}
 \le8K\max\hsset{1,M}2^{-\nu\ell}
\end{equation}
and
\begin{equation}\llabel{base-moment}
 \LpNorm{\mathcal H\hsparen{\mathcal Z_{1,1},\xi_1}-H\hsparen{\E\hsbrackets{X}}}_{L^p\hsparen{\Prob;\R^{\mathfrak d}}}\le2\mathscr A\dott
\end{equation}}
\argument{\cref{set:sample:antithetic.half-means}; \cref{set:sample:antithetic.positive-increment}; \lref{observer}; \lref{nested-output};
 the assumption that $\mathcal J_1$, $\xi_1$, and $\hsparen{\mathcal Z_{1,1},\mathcal Z_{1,2},\ldots}$ are independent;
 the assumption that $\mathcal Z_{1,k}$, $k\in\N$, are \iid;
 the assumption that $\hsparen{\mathcal Z_{1,1}}_*\hsparen{\Prob}=X_*\hsparen{\Prob}$;
 Fubini's theorem;
}{that for all $\ell\in\N$ it holds that
\begin{equation}\llabel{telescoping-means}
 \begin{gathered}
 u_{\ell+1,1}=\frac{u_{\ell,1}+v_{\ell,1}}{2},\qquad
 \hsparen{u_{\ell,1}}_*\hsparen{\Prob}=\hsparen{v_{\ell,1}}_*\hsparen{\Prob},\qquad
 \E\hsbrackets{\mathcal H\hsparen{\mathcal Z_{1,1},\xi_1}}=\E\hsbrackets{H\hsparen{u_{1,1}}},\\
 \text{and}\qquad
 \E\hsbrackets{\Delta_{\ell,1}}
 =\E\hsbrackets{H\hsparen{u_{\ell+1,1}}}-\E\hsbrackets{H\hsparen{u_{\ell,1}}}\dott
 \end{gathered}
\end{equation}}
\argument{the assumption that for all $\ell\in\N_0$ it holds that
 $\Prob\hsparen{\mathcal J_1=\ell}=\hsparen{1-q}q^\ell$; \lref{nested-output}; \lref{exponent-relations};
 \lref{mean-lipschitz}; \lref{mean-error}; \lref{eq:observer-error}; \lref{telescoping-means};
 the assumption that $\mathcal J_1$, $\xi_1$, and $\hsparen{\mathcal Z_{1,1},\mathcal Z_{1,2},\ldots}$ are independent;
 Fubini's theorem;
}{that
\begin{equation}\llabel{absolute-telescope}
 \sum_{\ell=1}^{\infty}\E\hsbrackets{\mathbf1_{\hsset{\omega\in\Omega\colon\mathcal J_1\hsparen{\omega}\ge\ell}}q^{-\ell}\hsabs{\Delta_{\ell,1}}}
 =\sum_{\ell=1}^{\infty}\E\hsbrackets{\hsabs{\Delta_{\ell,1}}}
 \le\frac{8K\max\hsset{1,M}}{2^\nu-1}<\infty
\end{equation}
and
\begin{equation}\llabel{unbiased-replica}
 \E\hsbrackets{\mathsf S_1}
 =\E\hsbrackets{\mathcal H\hsparen{\mathcal Z_{1,1},\xi_1}}+\sum_{\ell=1}^{\infty}\E\hsbrackets{\Delta_{\ell,1}}
 =\lim_{k\to\infty}\E\hsbrackets{H\hsparen{u_{k+1,1}}}
 =H\hsparen{\E\hsbrackets{X}}\dott
\end{equation}}
\argument{\lref{eq:sample:sum-observer-bound-components}; \lref{parameters};
 \lref{exponent-relations}; \lref{eq:observer-error}; \lref{base-moment};
 Minkowski's inequality;
}{that for all $k\in\N_0$ it holds that
\begin{equation}\llabel{eq:prefix-moment}
 \LpNorm{\mathcal H\hsparen{\mathcal Z_{1,1},\xi_1}-H\hsparen{\E\hsbrackets{X}}+\sum_{\ell=1}^kq^{-\ell}\Delta_{\ell,1}}_{L^p\hsparen{\Prob;\R^{\mathfrak d}}}
 \le\frac{\mathbf{D}}{1-q2^\nu}\hsparen{q2^\nu}^{-k}\dott
\end{equation}}
\argument{the assumption that for all $\ell\in\N_0$ it holds that
 $\Prob\hsparen{\mathcal J_1=\ell}=\hsparen{1-q}q^\ell$; \lref{eq:sample:sum-observer-bound}; \lref{nested-output};
 \lref{exponent-relations}; \lref{moment-constant}; \lref{unbiased-replica};
 \lref{eq:prefix-moment};
 the assumption that $\mathcal J_1$, $\xi_1$, and $\hsparen{\mathcal Z_{1,1},\mathcal Z_{1,2},\ldots}$ are independent;
 the fact that for all $t\in\hsparen{0,\infty}$ it holds that
 $\sum_{k=0}^{\infty}e^{-tk}\le\frac{e^{2t}}{t}$;
}{\lref{replica}\dott}
\startnewargseq
\argument{\lref{normalization}; \lref{average}; \lref{replica}; \lref{unbiased-replica};
 the assumption that $\mathsf S_1,\mathsf S_2,\ldots,\mathsf S_{\mathcal R}$ are \iid;
 \cref{lem:sample:mean} (applied with $p\curvearrowleft p$, $m\curvearrowleft\mathcal R$,
 $\mathcal E\curvearrowleft\R^{\mathfrak d}$,
 $\hsparen{\mathcal Z_i}_{i\in\hsset{1,2,\ldots,m}}\curvearrowleft
 \hsparen{\mathsf S_i-H\hsparen{\E\hsbrackets{X}}}_{i\in\hsset{1,2,\ldots,\mathcal R}}$
 in the notation of \cref{lem:sample:mean});
}{that
\begin{equation}\llabel{averaged-moment}
 \E\hsbrackets{Y}=H\hsparen{\E\hsbrackets{X}}
 \qquad\text{and}\qquad
 \LpNorm{Y-H\hsparen{\E\hsbrackets{X}}}_{L^p\hsparen{\Prob;\R^{\mathfrak d}}}
 \le2\mathbf{B}\mathcal R^{-1/\varrho}\le\mathscr A\dott
\end{equation}}
\argument{\lref{observer}; \lref{averaged-moment}; the triangle inequality;
}{\lref{output}\dott}
\startnewargseq
\argument{\lref{sampling-measure}; the assumption that $\hsparen{\Omega,\mathcal S,\Prob}$ is a probability space;
 Tonelli's theorem;
}{that $\hsparen{\mathbf\Omega,\mathbf S,\mathbf Q}$ is a probability space\dott}
\argument{the assumption that for all $\ell\in\N_0$ it holds that
 $\Prob\hsparen{\mathcal J_1=\ell}=\hsparen{1-q}q^\ell$; \lref{sampling-measure}; \lref{sampling-oracles};
 \lref{copied-inputs}; \lref{copied-samples};
 the assumption that $\mathcal J_1$, $\xi_1$, and $\hsparen{\mathcal Z_{1,1},\mathcal Z_{1,2},\ldots}$ are independent;
 the assumption that $\mathcal Z_{1,k}$, $k\in\N$, are \iid;
 the assumption that $\hsparen{\mathcal Z_{1,1}}_*\hsparen{\Prob}=X_*\hsparen{\Prob}$;
 Fubini's theorem;
}{that for all $m\in\N$ it holds that
\begin{equation}\llabel{product-input-law}
 \hsparen{\hsparen{\mathbf{J}_i,\boldsymbol{\xi}_i,
 \hsparen{\mathbf{Z}_{i,k}}_{k=1}^{m}}_{i\in\hsset{1,2,\ldots,\mathcal R}}}_*\hsparen{\mathbf Q}
 =\hsparen{\hsparen{\mathcal J_1}_*\hsparen{\Prob}\otimes\hsparen{\xi_1}_*\hsparen{\Prob}
 \otimes\hsparen{X_*\hsparen{\Prob}}^{\otimes m}}^{\otimes\mathcal R}\dott
\end{equation}}
\argument{\lref{nested-output}; \lref{average}; \lref{copied-inputs}; \lref{copied-sums};
 \lref{copied-average}; \lref{product-input-law};
 the assumption that $\mathsf S_1,\mathsf S_2,\ldots,\mathsf S_{\mathcal R}$ are \iid;
}{that
\begin{equation}\llabel{sampled-output-law}
 \mathbf Y_*\hsparen{\mathbf Q}=Y_*\hsparen{\Prob}\dott
\end{equation}}
\argument{\lref{sampled-output-law};}{\lref{law}\dott}
In the following let $J=\hsset{0}\cup\hsparen{\hsset{1,2}\times\hsset{1,2,\ldots,\mathcal R}}$.
\startnewargseq
\argument{\cref{set:sample:antithetic.half-means}; \cref{set:sample:antithetic.positive-increment}; \lref{nested-output};
 \lref{oracle-domains}; \lref{sampling-oracles}; \lref{sampling-charges};
 \lref{copied-inputs}; \lref{copied-samples}; \lref{copied-sums}; \lref{copied-means};
 \lref{copied-average}; \lref{copied-counts}; \lref{exponent-relations}; \lref{product-input-law};
 the fact that $\hsparen{\mathbf\Omega,\mathbf S,\mathbf Q}$ is a probability space;
 \cref{prop:sample:sum-work} (applied with
$\Omega\curvearrowleft\mathbf\Omega$,
$\mathcal S\curvearrowleft\mathbf S$,
$\Prob\curvearrowleft\mathbf Q$,
$q\curvearrowleft q$,
$d\curvearrowleft d$,
$\mathfrak d\curvearrowleft\mathfrak d$,
$\mathcal R\curvearrowleft\mathcal R$,
$\hsparen{\mathcal J_i}_{i\in\hsset{1,2,\ldots,\mathcal R}}\curvearrowleft
 \hsparen{\mathbf{J}_i}_{i\in\hsset{1,2,\ldots,\mathcal R}}$,
$\hsparen{\mathcal Z_{i,k}}_{\hsparen{i,k}\in\hsset{1,2,\ldots,\mathcal R}\times\N}\curvearrowleft
 \hsparen{\mathbf{Z}_{i,k}}_{\hsparen{i,k}\in\hsset{1,2,\ldots,\mathcal R}\times\N}$,
$\hsparen{\mathbf H_i}_{i\in\hsset{1,2,\ldots,\mathcal R}}\curvearrowleft
 \hsparen{\mathbf{H}_i}_{i\in\hsset{1,2,\ldots,\mathcal R}}$,
$\hsparen{u_{\ell,i}}_{\hsparen{\ell,i}\in\N_0\times\hsset{1,2,\ldots,\mathcal R}}\curvearrowleft
 \hsparen{\mathbf{u}_{\ell,i}}_{\hsparen{\ell,i}\in\N_0\times\hsset{1,2,\ldots,\mathcal R}}$,
$\hsparen{h_{\ell,i}}_{\hsparen{\ell,i}\in\N_0\times\hsset{1,2,\ldots,\mathcal R}}\curvearrowleft
 \hsparen{\mathbf{h}_{\ell,i}}_{\hsparen{\ell,i}\in\N_0\times\hsset{1,2,\ldots,\mathcal R}}$,
$\hsparen{S_{\ell,i}}_{\hsparen{\ell,i}\in\N_0\times\hsset{1,2,\ldots,\mathcal R}}\curvearrowleft
 \hsparen{\mathbf{s}_{\ell,i}}_{\hsparen{\ell,i}\in\N_0\times\hsset{1,2,\ldots,\mathcal R}}$,
$\hsparen{v_{\ell,i}}_{\hsparen{\ell,i}\in\N\times\hsset{1,2,\ldots,\mathcal R}}\curvearrowleft
 \hsparen{\mathbf{v}_{\ell,i}}_{\hsparen{\ell,i}\in\N\times\hsset{1,2,\ldots,\mathcal R}}$,
$Y\curvearrowleft\mathbf Y$,
$\mathcal M\curvearrowleft\mathcal M$,
$\mathfrak N\curvearrowleft\mathfrak N$,
$I\curvearrowleft J$,
$\hsparen{k_\alpha,l_\alpha,U_\alpha,\mathsf F_\alpha,c_\alpha}_{\alpha\in I}
 \curvearrowleft\hsparen{k_\alpha,l_\alpha,U_\alpha,F_\alpha,c_\alpha}_{\alpha\in J}$,
$\mathfrak C\curvearrowleft\mathbf{C}$,
$\mathcal O\curvearrowleft\mathbf{O}$
in the notation of \cref{prop:sample:sum-work});
}{that there exist
$\mathcal A\in\programspace\hsparen[\big]{\mathbf\Omega,
\hsparen{k_\alpha,l_\alpha,U_\alpha,F_\alpha,c_\alpha}_{\alpha\in J},\mathfrak d}$
and a measurable $\mathcal W\colon\mathbf\Omega\to\hsbrackets{0,\infty}$
which satisfy that for all $\eta\in\mathbf\Omega$ it holds that
\begin{equation}\llabel{base-program}
 \begin{gathered}
 \programoutput\hsparen{\mathcal A,\eta}=\mathbf Y\hsparen{\eta},\qquad
 \programcalls\hsparen{\mathcal A,\mathbb{T}_1,\eta}=\mathcal M\hsparen{\eta},\qquad
 \programcalls\hsparen{\mathcal A,\mathbb{T}_2,\eta}=\mathfrak N\hsparen{\eta},\\
 \text{and}\qquad
 \programcost\hsparen{\mathcal A,\mathbb{T}_0,\eta}\le\mathcal W\hsparen{\eta}\dott
 \end{gathered}
\end{equation}}
In the following let $\mathscr I=\bigcup_{a=1}^{\infty}\hsparen{\R\cup\hsset{\varnothing}\cup\bigcup_{b=1}^{\infty}\N_0^b}^a$,
let $m,N\in\N$, $\mathsf P=\hsparen{\mathsf P_1,\ldots,\mathsf P_{\mathfrak d}}
\in\hsset{1,2,\ldots,m}^{\mathfrak d}$,
$\mathfrak L=\hsparen{\mathfrak L_1,\ldots,\mathfrak L_{N}}\in\mathscr I^{N}$ satisfy
\begin{equation}\llabel{base-code}
 \mathcal A=\hsparen{\mathbf\Omega,
 \hsparen{k_\alpha,l_\alpha,U_\alpha,F_\alpha,c_\alpha}_{\alpha\in J},
 m,N,\mathfrak d,\mathsf P,\mathfrak L},
\end{equation}
let $\lambda\colon\hsset{0,1,\ldots,N}\to\hsset{0,1,\ldots,N+\mathcal R}$
satisfy for all $k\in\hsset{0,1,\ldots,N}$ that
\begin{equation}\llabel{address-shift}
 \lambda\hsparen{k}=
 \begin{cases}
 0&\colon k=0\\
 \mathcal R+k&\colon k\ge1,
 \end{cases}
\end{equation}
let $\mathscr V=\hsparen{\mathscr V_1,\ldots,\mathscr V_{N+\mathcal R}}
\in\mathscr I^{N+\mathcal R}$ satisfy for all $i\in\hsset{1,2,\ldots,\mathcal R}$,
$k\in\hsset{1,2,\ldots,N}$ that
\begin{equation}\llabel{added-queries}
 \mathscr V_i=\hsparen{7,\hsparen{3,i},\varnothing,\hsparen{m+1},i+1}
\end{equation}
and
\begin{equation}\llabel{shifted-instructions}
 \mathscr V_{\mathcal R+k}=
 \begin{cases}
 \hsparen{\coord{\mathfrak L_k}{1},\coord{\mathfrak L_k}{2},
 \coord{\mathfrak L_k}{3},\lambda\hsparen{\coord{\mathfrak L_k}{4}}}
 &\colon\coord{\mathfrak L_k}{1}\in\hsset{0,1}\\
 \hsparen{\coord{\mathfrak L_k}{1},\coord{\mathfrak L_k}{2},
 \coord{\mathfrak L_k}{3},\coord{\mathfrak L_k}{4},
 \lambda\hsparen{\coord{\mathfrak L_k}{5}}}
 &\colon\coord{\mathfrak L_k}{1}\in\hsset{2,3,4,5,7}\\
 \hsparen{6,\coord{\mathfrak L_k}{2},\coord{\mathfrak L_k}{3},
 \lambda\hsparen{\coord{\mathfrak L_k}{4}},
 \lambda\hsparen{\coord{\mathfrak L_k}{5}}}
 &\colon\coord{\mathfrak L_k}{1}=6,
 \end{cases}
\end{equation}
let
\begin{equation}\llabel{augmented-program}
 \mathbf A=\hsparen{\mathbf\Omega,
 \hsparen{k_\alpha,l_\alpha,U_\alpha,F_\alpha,c_\alpha}_{\alpha\in I},
 m+1,N+\mathcal R,\mathfrak d,\mathsf P,\mathscr V},
\end{equation}
and let $\mathcal T\colon\mathbf\Omega\to\hsbrackets{0,\infty}$ satisfy for all
$\omega=\hsparen{\omega_1,\ldots,\omega_{\mathcal R}}\in\Omega^{\mathcal R}$,
$z\in\hsparen{0,1}^{\mathcal R}$ that
\begin{equation}\llabel{total-charge}
 \mathcal T\hsparen{\omega,z}
 =\mathcal W\hsparen{\omega,z}+\sum_{i=1}^{\mathcal R}\mathcal C\hsparen{\omega_i}\ifnocf.
\end{equation}
\cfload[.]
We claim that for all $\omega=\hsparen{\omega_1,\ldots,\omega_{\mathcal R}}\in\Omega^{\mathcal R}$,
$z\in\hsparen{0,1}^{\mathcal R}$, $\eta\in\mathbf\Omega$ with $\eta=\hsparen{\omega,z}$ it holds that
$\mathbf A\in\programspace\hsparen[\big]{\mathbf\Omega,
\hsparen{k_\alpha,l_\alpha,U_\alpha,F_\alpha,c_\alpha}_{\alpha\in I},\mathfrak d}$ and that
\begin{equation}\llabel{prepared-program}
 \begin{gathered}
 \programoutput\hsparen{\mathbf A,\eta}=\programoutput\hsparen{\mathcal A,\eta},\qquad
 \programcalls\hsparen{\mathbf A,\mathbb{T}_1,\eta}=\programcalls\hsparen{\mathcal A,\mathbb{T}_1,\eta},\\
 \programcalls\hsparen{\mathbf A,\mathbb{T}_2,\eta}=\programcalls\hsparen{\mathcal A,\mathbb{T}_2,\eta},\qquad
 \programcost\hsparen{\mathbf A,\mathbb{T}_0,\eta}=\programcost\hsparen{\mathcal A,\mathbb{T}_0,\eta},\\
 \text{and}\qquad
 \programcost\hsparen{\mathbf A,\mathbb{T}_0\cup\mathbb{T}_3,\eta}
 =\programcost\hsparen{\mathcal A,\mathbb{T}_0,\eta}
 +\sum_{i=1}^{\mathcal R}\mathcal C\hsparen{\omega_i}.
 \end{gathered}
\end{equation}
To prove \lref{prepared-program}, let
$\omega=\hsparen{\omega_1,\ldots,\omega_{\mathcal R}}\in\Omega^{\mathcal R}$,
$z\in\hsparen{0,1}^{\mathcal R}$, $\eta=\hsparen{\omega,z}$ \cfload.
\startnewargseq
\argument{\lref{charge-sets}; \lref{base-program}; \lref{base-code};
}{that there exist $L\in\N$,
$\mathsf a\in\hsset{0,1,\ldots,N}^{\hsset{0,1,\ldots,L}}$,
$\mathsf x\in\hsparen{\R^{m}}^{\hsset{0,1,\ldots,L}}$,
$\mathsf c\in\hsbrackets{0,\infty}^{\hsset{0,1,\ldots,L-1}}$,
$\mathsf t\in\hsparen{\mathbb T_0\cup\mathbb T_1\cup\mathbb T_2}^{\hsset{0,1,\ldots,L-1}}$
which satisfy that
\begin{equation}\llabel{base-run}
 \programruns\hsparen{\mathcal A,\eta}
 =\hsset{\hsparen{L,\mathsf a,\mathsf x,\mathsf c,\mathsf t}}\dott
\end{equation}}
In the following let
$\widetilde{\mathsf a}\colon\hsset{0,1,\ldots,\mathcal R+L}\to\hsset{0,1,\ldots,N+\mathcal R}$,
$\widetilde{\mathsf x}\colon\hsset{0,1,\ldots,\mathcal R+L}\to\R^{m+1}$,
$\widetilde{\mathsf c}\colon\hsset{0,1,\ldots,\mathcal R+L-1}\to\hsbrackets{0,\infty}$, and
$\widetilde{\mathsf t}\colon\hsset{0,1,\ldots,\mathcal R+L-1}\to\bigcup_{a=0}^3\mathbb T_a$
satisfy for all $k\in\hsset{0,1,\ldots,\mathcal R-1}$,
$s\in\hsset{0,1,\ldots,L}$, $\iota\in\hsset{0,1,\ldots,L-1}$ that
\begin{equation}\llabel{prefix-run}
 \begin{gathered}
 \widetilde{\mathsf a}\hsparen{k}=k+1,\qquad
 \widetilde{\mathsf x}\hsparen{k}=0,\qquad
 \widetilde{\mathsf c}\hsparen{k}=c_{\hsparen{3,k+1}}\hsparen{\eta,\varnothing},\qquad
 \widetilde{\mathsf t}\hsparen{k}=\hsparen{1,\hsparen{3,k+1}},
 \end{gathered}
\end{equation}
\begin{equation}\llabel{lifted-run}
 \widetilde{\mathsf a}\hsparen{\mathcal R+s}=\lambda\hsparen{\mathsf a\hsparen{s}},\quad
 \widetilde{\mathsf x}\hsparen{\mathcal R+s}=\mathsf x\hsparen{s}\mathbin{\frown}\hsparen{0},\quad
 \widetilde{\mathsf c}\hsparen{\mathcal R+\iota}=\mathsf c\hsparen{\iota},
 \quad\text{and}\quad
 \widetilde{\mathsf t}\hsparen{\mathcal R+\iota}=\mathsf t\hsparen{\iota}\ifnocf.
\end{equation}
\cfload[.]
\startnewargseq
\argument{
 \cref{def:cost:register.register-transition}; \cref{def:cost:register.register-runs};
 \lref{oracle-domains}; \lref{sampling-oracles}; \lref{base-code};
 \lref{address-shift}; \lref{added-queries}; \lref{shifted-instructions};
 \lref{augmented-program}; \lref{base-run}; \lref{prefix-run}; \lref{lifted-run};
}{that
\begin{equation}\llabel{augmented-run}
 \programruns\hsparen{\mathbf A,\eta}
 =\hsset{\hsparen{\mathcal R+L,\widetilde{\mathsf a},\widetilde{\mathsf x},
 \widetilde{\mathsf c},\widetilde{\mathsf t}}}\dott
\end{equation}}
\argument{\lref{charge-sets}; \lref{sampling-charges}; \lref{base-program};
 \lref{base-code}; \lref{augmented-program}; \lref{base-run};
 \lref{prefix-run}; \lref{lifted-run}; \lref{augmented-run};
 the fact that $\omega\in\Omega^{\mathcal R}$, $z\in\hsparen{0,1}^{\mathcal R}$, $\eta\in\mathbf\Omega$
 with $\eta=\hsparen{\omega,z}$ were arbitrary;
}{\lref{prepared-program}\dott}

\startnewargseq
\argument{\lref{nested-output}; \lref{copied-inputs}; \lref{copied-sums}; \lref{copied-average};
 \lref{sampled-output-law}; \lref{base-program}; \lref{augmented-program};
 \lref{total-charge}; \lref{prepared-program};
 the assumption that $\mathcal C$ is measurable;
 the fact that $\mathcal W$ is measurable;
}{\lref{computation}\dott}
\startnewargseq
\argument{the assumption that for all $\ell\in\N_0$ it holds that
 $\Prob\hsparen{\mathcal J_1=\ell}=\hsparen{1-q}q^\ell$; \lref{copied-counts}; \lref{product-input-law};
 Tonelli's theorem;
}{that
\begin{equation}\llabel{expected-counts}
 \E_{\mathbf Q}\hsbrackets{\mathcal M}=\frac{\mathcal R\hsparen{1-q}}{1-2q}
 \qquad\text{and}\qquad
 \E_{\mathbf Q}\hsbrackets{\mathfrak N}=\frac{\mathcal R\hsparen{1+q}}{1-q}\dott
\end{equation}}
\argument{\lref{eq:sample:sum-observer-bound-components}; \lref{eq:sample:sum-observer-bound};
 \lref{normalization}; \lref{parameters}; \lref{exponent-relations}; \lref{moment-constant};
}{that
\begin{equation}\llabel{replication-bound}
 \textstyle\frac{2\mathbf{B}}{\mathscr A}
 \le64\hsparen[\big]{1+\frac{K\max\hsset{1,M}}{\mathscr A}}
       \hsparen[\big]{\frac{24n}{\theta}}^{1/p}
 \quad\text{and}\quad
 \mathcal R
 \le2\hsbrackets[\big]{64\hsparen[\big]{1+\frac{K\max\hsset{1,M}}{\mathscr A}}}^{\varrho}
       \hsparen[\big]{\frac{24}{\theta}}^{\varrho-1}n^{\varrho-1}
 \le\frac{\theta\mathbf{c}}{16}n^{\varrho-1}\dott
\end{equation}}
\argument{\lref{expected-counts}; \lref{replication-bound};
 the assumption that $q\le2^{-1}-\hsparen{32n}^{-1}\theta$;
 the fact that $\theta<1$ and $n\ge1$;
}{\lref{bounds}\dott}
\end{aproof}

\begin{athm}{proposition}{prop:sample:sum-one-replica}
Let $\hsparen{\Omega,\mathcal S,\Prob}$ be a probability space,
let $\theta\in\hsparen{0,1}$, $n\in\N$,
$\mathfrak p\in\mathbb Q\cap\hsbrackets{2^{-1}-\hsparen{16n}^{-1}\theta,2^{-1}-\hsparen{32n}^{-1}\theta}$,
let $\kappa=\hsparen{\mathfrak p}^{\theta/n-1}2^{\theta/(2n)-1}$,
let $\mathcal Z_i\colon\Omega\to\hsset{-1,1}$, $i\in\N$, be \iid\ \RVs\ with
$\Prob\hsparen{\mathcal Z_1=-1}=\Prob\hsparen{\mathcal Z_1=1}=1/2$,
for every $\ell\in\N$ let $u_\ell\colon\Omega\to\R$,
$v_\ell\colon\Omega\to\R$, and $\Delta_\ell\colon\Omega\to\R$ satisfy
\begin{equation}\llabel{increments}
 u_\ell=2^{1-\ell}\sum_{i=1}^{2^{\ell-1}}\mathcal Z_i,\qquad
 v_\ell=2^{1-\ell}\sum_{i=2^{\ell-1}+1}^{2^\ell}\mathcal Z_i,
 \qquad\text{and}\qquad
 \Delta_\ell=\frac{\hsabs{u_\ell+v_\ell}-\hsabs{u_\ell}-\hsabs{v_\ell}}{2},
\end{equation}
for every $q\in\hsparen{0,1/2}$ let $\mathcal J_q\colon\Omega\to\N_0$ be a \RV\ with
$\forall\,k\in\N_0\colon\Prob\hsparen{\mathcal J_q=k}=\hsparen{1-q}q^k$,
assume for all $q\in\hsparen{0,1/2}$ that $\mathcal J_q$ and
$\hsparen{\mathcal Z_1,\mathcal Z_2,\ldots}$ are independent,
and for every $q\in\hsparen{0,1/2}$ let $S\hsparen{q}\colon\Omega\to\R$ satisfy
\begin{equation}\llabel{stopped-sum}
 S\hsparen{q}=1+\sum_{\ell=1}^{\mathcal J_q}q^{-\ell}\Delta_\ell\ifnocf.
\end{equation}
\cfload[.]
Then
\begin{enumerate}[label=(\roman*)]
\item\llabel{lower} it holds that
$\E\hsbrackets{\hsabs{S\hsparen{\mathfrak p}}^{2-\theta/n}}
\ge\frac{\hsparen{1-\mathfrak p}2^{\theta/n-2}\kappa^2}{576\hsparen{1-\kappa}}
\ge\frac{n}{4608\theta\ln2}$
and
\item\llabel{variance} it holds for all $q\in\hsparen{0,1/2}$ that
$\E\hsbrackets{\hsabs{S\hsparen{q}}^2}=\infty$.
\end{enumerate}
\cfout
\end{athm}
\begin{aproof}
\csname @cref@compressfalse\endcsname
Throughout this proof for every $\ell\in\N$ let $E_\ell=\hsset{\omega\in\Omega\colon
\hsparen{u_\ell\hsparen{\omega}\ge2^{-\ell/2}}\land
\hsparen{v_\ell\hsparen{\omega}\le-2^{-\ell/2}}}$ \cfload.
\startnewargseq
\argument{
 \lref{increments};
 the assumption that for all $i\in\N$ it holds that $\hsabs{\mathcal Z_i}=1$;
 the triangle inequality;
}{that for all $\ell\in\N$ it holds that $\hsabs{u_\ell}\le1$, $\hsabs{v_\ell}\le1$, and
\begin{equation}\llabel{nonnegative-gap}
 0\le-\Delta_\ell=\frac{\hsabs{u_\ell}+\hsabs{v_\ell}-\hsabs{u_\ell+v_\ell}}{2}\dott
\end{equation}}
\argument{
 \lref{increments};
 the assumption that $\mathcal Z_i$, $i\in\N$, are \iid;
 the assumption that $\Prob\hsparen{\mathcal Z_1=-1}=\Prob\hsparen{\mathcal Z_1=1}=1/2$;
}{that for all $\ell\in\N$ it holds that
$\hsparen{u_\ell}_*\hsparen{\Prob}
=\hsparen{-u_\ell}_*\hsparen{\Prob}
=\hsparen{v_\ell}_*\hsparen{\Prob}$,
$\E\hsbrackets{\hsparen{u_\ell}^2}=2^{1-\ell}$, and
\begin{equation}\llabel{moments}
 \E\hsbrackets{\hsparen{u_\ell}^4}
 =3\hsparen{2^{2-2\ell}}-2^{4-3\ell}
 \le3\hsparen{2^{2-2\ell}}\dott
\end{equation}}
\argument{
 \lref{moments};
 the Paley--Zygmund inequality;
}{that for all $\ell\in\N$ it holds that
\begin{equation}\llabel{eq:tail}
 \begin{split}
 \Prob\hsparen{u_\ell\ge2^{-\ell/2}}
 =\Prob\hsparen{v_\ell\le-2^{-\ell/2}}\ge\frac{\hsparen{\E\hsbrackets{\hsparen{u_\ell}^2}}^2}
 {8\E\hsbrackets{\hsparen{u_\ell}^4}}\ge\frac{1}{24}\dott
 \end{split}
\end{equation}}
\argument{
 \lref{increments}; \lref{nonnegative-gap}; \lref{eq:tail};
 the assumption that $\mathcal Z_i$, $i\in\N$, are independent;
}{that for all $\ell\in\N$ it holds that
\begin{equation}\llabel{event-probability}
 \Prob\hsparen{E_\ell}
 =\Prob\hsparen{u_\ell\ge2^{-\ell/2}}
  \Prob\hsparen{v_\ell\le-2^{-\ell/2}}
 \ge\frac{1}{576}
\end{equation}
and that for all $\ell\in\N$, $\omega\in E_\ell$ it holds that
\begin{equation}\llabel{event-gap}
 -\Delta_\ell\hsparen{\omega}
 =\min\hsset{\hsabs{u_\ell\hsparen{\omega}},\hsabs{v_\ell\hsparen{\omega}}}
 \ge2^{-\ell/2}\dott
\end{equation}}
\argument{
 \lref{stopped-sum}; \lref{nonnegative-gap}; \lref{event-gap};
 the fact that for all $q\in\hsparen{0,1/2}$, $\ell\in\hsset{2,3,\ldots}$ it holds that $q^{-\ell}2^{-\ell/2}\ge2$;
}{that for all $q\in\hsparen{0,1/2}$, $\ell\in\hsset{2,3,\ldots}$,
$\omega\in E_\ell$ with $\mathcal J_q\hsparen{\omega}=\ell$ it holds that
\begin{equation}\llabel{eq:terminal}
 \hsabs{S\hsparen{q}\hsparen{\omega}}
 =-1-\sum_{i=1}^{\ell}q^{-i}\Delta_i\hsparen{\omega}
 \ge q^{-\ell}2^{-\ell/2}-1
 \ge\frac{q^{-\ell}2^{-\ell/2}}{2}\dott
\end{equation}}
\argument{
 \lref{event-probability}; \lref{eq:terminal};
 the assumption that for all $q\in\hsparen{0,1/2}$, $k\in\N_0$ it holds that $\Prob\hsparen{\mathcal J_q=k}=\hsparen{1-q}q^k$;
 the assumption that for all $q\in\hsparen{0,1/2}$ it holds that $\mathcal J_q$ and $\hsparen{\mathcal Z_1,\mathcal Z_2,\ldots}$ are independent;
 Tonelli's theorem;
}{that for all $q\in\hsparen{0,1/2}$, $r\in\hsparen{0,\infty}$ it holds that
\begin{equation}\llabel{moment-lower-bound}
 \E\hsbrackets{\hsabs{S\hsparen{q}}^r}
 \ge\frac{\hsparen{1-q}2^{-r}}{576}
 \sum_{\ell=2}^{\infty}\hsparen{q^{1-r}2^{-r/2}}^\ell\dott
\end{equation}}
\argument{
 the assumption that $\kappa=\hsparen{\mathfrak p}^{\theta/n-1}2^{\theta/(2n)-1}$;
 the assumption that $\mathfrak p\in\hsbrackets{2^{-1}-\hsparen{16n}^{-1}\theta,2^{-1}-\hsparen{32n}^{-1}\theta}$;
 the fact that $0<\theta/n<1$;
 the fact that for all $x\in\hsbrackets{0,1/8}$ it holds that $0\le-\ln\hsparen{1-x}\le8x/7$;
}{that
\begin{equation}\llabel{kappa-bounds}
 \begin{gathered}
 2^{-\theta/(2n)}\le\kappa
 \le\exp\hsparen[\bigg]{-\frac{\theta}{n}\hsparen[\bigg]{\frac{\ln2}{2}-\frac{1}{7}}}<1,\\
 \kappa^2\ge\frac{1}{2},
 \qquad\text{and}\qquad
 1-\kappa\le1-2^{-\theta/(2n)}\le\frac{\theta\ln2}{2n}\dott
 \end{gathered}
\end{equation}}
\argument{
 \lref{moment-lower-bound}; \lref{kappa-bounds};
 the fact that $1-\mathfrak p\ge1/2$;
 the fact that $2^{\theta/n-2}\ge1/4$;
}{\lref{lower}\dott}
\startnewargseq
\argument{
 \lref{moment-lower-bound};
}{\lref{variance}\dott}
\end{aproof}

\endgroup

\section{A compatible gradient recursion}\label{sec:recursion}

In this section we construct recursive Monte Carlo estimators for the gradient lift $z_j=(v_j,\nabla_x v_j)$ of the $j$-th Picard iterate $v_j$ and for the scaled directional derivative of $z_j$.
In \cref{prop:rec:moments} below we bound their $L^p$ norms, with $p$ decreasing by the same amount at each Picard step.
In \cref{thm:rec:compatibility} below we prove that both estimators are unbiased before the stopping rule is applied.

\begingroup
\renewcommand{\creflastconjunction}{, and~}
\csname @cref@compressfalse\endcsname
\makeatletter\let\th@remark\th@plain\makeatother

\begin{athm}{definition}{def:rec:directional}
Let $d,m\in\N$, $w\in C^1\hsparen{\R^d,\R^m}$ \cfload.
Then
\begin{enumerate}[label=(\roman*)]
\item\llabel{constant} for every $e\in\R^d$ we denote by
$\mathbb{D}_e w\in C\hsparen{\R^d,\R^m}$ the function which satisfies for all $x\in\R^d$ that
$\hsparen{\mathbb{D}_e w}\hsparen{x}=w'\hsparen{x}e$ and
\item\llabel{variable} for every $e\in C\hsparen{\R^d,\R^d}$ we denote by
$\mathbb{D}_e w\in C\hsparen{\R^d,\R^m}$ the function which satisfies for all $x\in\R^d$ that
$\hsparen{\mathbb{D}_e w}\hsparen{x}=w'\hsparen{x}e\hsparen{x}$.
\end{enumerate}
\cfout
\end{athm}

\begin{athm}{setting}{set:rec:data}
Assume \cref{set:analytic:seeds}, let $T\in\hsparen{0,\infty}$, $d\in\N$,
$B,L_1,L_2,G_0,G_1,K\in\R$, $\iota\in\hsset{0,1}$,
$\Phi=\hsparen{\Phi\hsparen{t,x,\hsparen{y,p}}}_{\hsparen{t,x,y,p}\in\hsbrackets{0,T}\times\R^d\times\R\times\R^d}
\in C\hsparen{\hsbrackets{0,T}\times\R^d\times\R^{d+1},\R}$,
$\varphi=\hsparen{\varphi\hsparen{x}}_{x\in\R^d}\in C^\infty\hsparen{\R^d,\R}$,
assume for all $t\in\hsbrackets{0,T}$ that
$\Phi\hsparen{t,\cdot,\cdot}\in C^\infty\hsparen{\R^{2d+1},\R}$,
assume for all $\alpha\in\hsparen{\N_0}^{2d+1}$, $\beta\in\hsparen{\N_0}^d$ that
\begin{equation}\llabel{eq:rec:data-smoothness}
 \sup\nolimits_{t\in\hsbrackets{0,T}}
 \supnorm{\partial^\alpha\hsbrackets{\Phi\hsparen{t,\cdot,\cdot}}}_\infty
 +\supnorm{\partial^\beta\varphi}_\infty<\infty
 \qquad\text{and}\qquad
 \supnorm{\Phi}_\infty\le B,
\end{equation}
assume $\sup\nolimits_{t\in\hsbrackets{0,T},\,x\in\R^d}
\lipconstant\hsparen{\Phi\hsparen{t,x,\cdot}}\le L_1$,
assume
\begin{equation}\llabel{eq:rec:data-spatial}
 \supnorm{\varphi}_\infty\le G_0,\qquad
 \supnorm{\grad[x]{\varphi}}_\infty\le G_1,
 \qquad\text{and}\qquad
 \sup\nolimits_{t\in\hsbrackets{0,T},\,x\in\R^d,\,w\in\R^{d+1}}
 \hsabs{\hsparen{\grad[x]{\Phi}}\hsparen{t,x,w}}\le L_2,
\end{equation}
let $v_j=\hsparen{v_j\hsparen{t,x}}_{\hsparen{t,x}\in\hsbrackets{0,T}\times\R^d}
\colon\hsbrackets{0,T}\times\R^d\to\R$, $j\in\N_0$,
and $z_j\colon\hsbrackets{0,T}\times\R^d\to\R^{d+1}$, $j\in\N_0$,
satisfy for all $j\in\N$, $t\in\hsbrackets{0,T}$ that
$v_0=0$, $z_0=0$,
$z_j\hsparen{t,\cdot}=\hsparen{v_j\hsparen{t,\cdot},\hsparen{\grad[x]{v_j}}\hsparen{t,\cdot}}$, and
\begin{equation}\llabel{eq:rec:picard}
 v_j\hsparen{t,\cdot}=\heatP_t \varphi+\int_0^t\heatP_{t-s}
 \Phi\hsparen{s,\cdot,\hsparen{v_{j-1}\hsparen{s,\cdot},\hsparen{\grad[x]{v_{j-1}}}\hsparen{s,\cdot}}}\dd s,
\end{equation}
let $R\in\R$ satisfy
$R>\hsbrackets[\big]{\hsparen{G_0+TB}^2+\hsparen{G_1+2\hsparen{T/\pi}^{1/2}B}^2}^{1/2}$,
let $\mathsf Q\colon\R^{d+1}\to\R^{d+1}$ satisfy for all
$a\in\R$, $q\in\R^d$ that $\mathsf Q\hsparen{a,q}=\hsparen{\hsparen{1-\iota}a,q}$,
let $\mathfrak C\colon\R^{d+1}\to\hsset{w\in\R^{d+1}\colon\hsabs{w}\le2R}$ satisfy
for all $w\in\R^{d+1}$ with $\hsabs{w}\le R$ that
$\mathfrak C\hsparen{w}=w$ and $\lipconstant\hsparen{\mathfrak C}\le3$,
let $H\colon\hsbrackets{0,T}\times\R^d\times\R^{d+1}\to\R^d\times\R^{d+1}$ satisfy for all
$t\in\hsbrackets{0,T}$, $x\in\R^d$, $z\in\R^{d+1}$, $w=\hsparen{y,p}\in\R\times\R^d$
with $w=\mathfrak C\hsparen{z}$ that
$K=\sup\nolimits_{s\in\hsbrackets{0,T},\,b\in\R^d}\lipconstant\hsparen{H\hsparen{s,b,\cdot}}$ and
\begin{multline}\llabel{eq:rec:clampedH}
 H\hsparen{t,x,z}=\hsparen[\big]{\hsparen{\grad[p]{\Phi}}\hsparen{t,x,w},
 \hsparen[\big]{\Phi\hsparen{t,x,w}-\hsparen{1-\iota}\hsinner{\hsparen{\grad[p]{\Phi}}\hsparen{t,x,w},p},
 \\
 \hsparen{\grad[x]{\Phi}}\hsparen{t,x,w}+\hsparen{\partial_y\Phi}\hsparen{t,x,w}p}},
\end{multline}
and let $\mathfrak K\in\R$ satisfy
$\mathfrak K=1+\sup\nolimits_{t\in\hsbrackets{0,T},\,x\in\R^d,\,w\in\R^{d+1},\,\hsabs{w}\le2R}
\operatornorm{\hsparen{\partial_w\grad[\hsparen{x,w}]{\Phi}}\hsparen{t,x,w}}_{\op}$ \cfload.
\end{athm}

\subsection{The scalar iterates and the lifted coefficients}
\begin{athm}{lemma}{lem:rec:deterministic}
Assume \cref{set:rec:data} and let $\phi\colon\hsbrackets{0,T}\times\R^d\times\R^{d+1}\to\R^d$ and
$\psi\colon\hsbrackets{0,T}\times\R^d\times\R^{d+1}\to\R^{d+1}$ satisfy for all
$t\in\hsbrackets{0,T}$, $x\in\R^d$, $w=\hsparen{y,p}\in\R\times\R^d$ that
$\phi\hsparen{t,x,w}=\hsparen{\grad[p]{\Phi}}\hsparen{t,x,w}$ and
\begin{equation}\llabel{eq:rec:coefficients}
 \psi\hsparen{t,x,w}=\hsparen[\big]{\Phi\hsparen{t,x,w}-\hsparen{1-\iota}\hsinner{\phi\hsparen{t,x,w},p},
 \hsparen{\grad[x]{\Phi}}\hsparen{t,x,w}+\hsparen{\partial_y\Phi}\hsparen{t,x,w}p}\ifnocf.
\end{equation}
\cfload[.]
Then \cfadd{def:rec:directional}
\begin{enumerate}[label=(\roman*)]
\item\llabel{smoothness} it holds for all $j\in\N_0$, $\alpha\in\hsparen{\N_0}^d$ that
$\sup_{t\in\hsbrackets{0,T},\,x\in\R^d}\hsabs{\hsparen{\partial^\alpha\hsbrackets{v_j\hsparen{t,\cdot}}}\hsparen{x}}<\infty$,
\item\llabel{region} it holds for all $j\in\N$, $t\in\hsbrackets{0,T}$ that
\begin{equation}\llabel{eq:rec:region}
 \supnorm{v_j\hsparen{t,\cdot}}_\infty\le G_0+TB
 \qquad\text{and}\qquad
 \supnorm{\hsparen{\grad[x]{v_j}}\hsparen{t,\cdot}}_\infty\le G_1+2\hsparen{T/\pi}^{1/2}B,
\end{equation}
\item\llabel{flux} it holds for all $t\in\hsbrackets{0,T}$, $v\in C^2\hsparen{\R^d,\R}$,
$z\in C^1\hsparen{\R^d,\R^{d+1}}$, $x\in\R^d$ with $z=\hsparen{v,\grad{v}}$ that
\begin{equation}\llabel{eq:rec:flux}
 \mathsf Q\hsparen{\mathbb{D}_{\phi\hsparen{t,\cdot,z\hsparen{\cdot}}}z}\hsparen{x}+\psi\hsparen{t,x,z\hsparen{x}}
 =\hsparen[\big]{\Phi\hsparen{t,x,z\hsparen{x}},\hsparen{\grad{\hsbrackets{\Phi\hsparen{t,\cdot,z\hsparen{\cdot}}}}}\hsparen{x}},
\end{equation}
and
\item\llabel{coefficient} it holds for all $t\in\hsbrackets{0,T}$, $\xi\in\R^d$, $x,y\in\R^{d+1}$ that
$\hsabs{H\hsparen{t,\xi,x}}\le64\hsparen{1+R}\hsparen{1+B+L_1+L_2}$ and
$\hsabs{H\hsparen{t,\xi,x}-H\hsparen{t,\xi,y}}
\le64\hsparen{1+R}\hsparen{1+B+L_1+L_2}\mathfrak K\hsabs{x-y}$.
\end{enumerate}
\cfout
\end{athm}
\begin{aproof}
Throughout this proof for every $j\in\N_0$ let
$\mathbf k_j=\hsparen{\mathbf k_j\hsparen{s,x}}_{\hsparen{s,x}\in\hsopenclosed{0,T}\times\R^d}
\colon\hsopenclosed{0,T}\times\R^d\to\R$ satisfy for all $s\in\hsopenclosed{0,T}$, $x\in\R^d$ that
\begin{equation}\llabel{source}
 \mathbf k_j\hsparen{s,x}
 =\Phi\hsparen{s,x,\hsparen{v_j\hsparen{s,x},\hsparen{\grad[x]{v_j}}\hsparen{s,x}}}\ifnocf.
\end{equation}
\cfload[.]
\startnewargseq
We claim that for all $j\in\N_0$, $\alpha\in\hsparen{\N_0}^d$ it holds that
$\hsparen{\hsbrackets{0,T}\times\R^d\ni\hsparen{t,x}\mapsto
 \hsparen{\partial^\alpha\hsbrackets{v_j\hsparen{t,\cdot}}}\hsparen{x}\in\R}
 \in C\hsparen{\hsbrackets{0,T}\times\R^d,\R}$ and
\begin{equation}\llabel{smoothness-claim}
 \textstyle \sup_{s\in\hsbrackets{0,T},\,x\in\R^d}\hsabs{\hsparen{\partial^\alpha\hsbrackets{v_j\hsparen{s,\cdot}}}\hsparen{x}}<\infty.
\end{equation}
We now prove \lref{smoothness-claim} by induction on $j\in\N_0$.
For the base case $j=0$:
\argument{
 \cref{set:rec:data.eq:rec:picard};
}{that for all $\alpha\in\hsparen{\N_0}^d$ it holds that
$\hsparen{\hsbrackets{0,T}\times\R^d\ni\hsparen{t,x}\mapsto
 \hsparen{\partial^\alpha\hsbrackets{v_0\hsparen{t,\cdot}}}\hsparen{x}\in\R}
 \in C\hsparen{\hsbrackets{0,T}\times\R^d,\R}$ and
\begin{equation}\llabel{smoothness-base}
 \textstyle \sup_{s\in\hsbrackets{0,T},\,x\in\R^d}\hsabs{\hsparen{\partial^\alpha\hsbrackets{v_0\hsparen{s,\cdot}}}\hsparen{x}}=0\dott
\end{equation}}
This proves \lref{smoothness-claim} in the base case $j=0$.
For the induction step we assume that there exists $\ell\in\N_0$ which satisfies for all
$\alpha\in\hsparen{\N_0}^d$ that
$\hsparen{\hsbrackets{0,T}\times\R^d\ni\hsparen{t,x}\mapsto
 \hsparen{\partial^\alpha\hsbrackets{v_\ell\hsparen{t,\cdot}}}\hsparen{x}\in\R}
 \in C\hsparen{\hsbrackets{0,T}\times\R^d,\R}$ and
\begin{equation}\llabel{induction-hypothesis}
 \textstyle \sup_{s\in\hsbrackets{0,T},\,x\in\R^d}\hsabs{\hsparen{\partial^\alpha\hsbrackets{v_\ell\hsparen{s,\cdot}}}\hsparen{x}}<\infty\ifnocf.
\end{equation}
\cfload[.]
\startnewargseq
\argument{
 \cref{set:rec:data.eq:rec:data-smoothness}; \lref{source}; \lref{induction-hypothesis};
 the assumption that $\Phi\in C\hsparen{\hsbrackets{0,T}\times\R^d\times\R^{d+1},\R}$;
 the assumption that for all $s\in\hsbrackets{0,T}$ it holds that
 $\Phi\hsparen{s,\cdot,\cdot}\in C^\infty\hsparen{\R^{2d+1},\R}$;
 the chain rule;
}{that for all $s\in\hsopenclosed{0,T}$, $\alpha\in\hsparen{\N_0}^d$ it holds that
$\mathbf k_\ell\in C\hsparen{\hsopenclosed{0,T}\times\R^d,\R}$,
$\mathbf k_\ell\hsparen{s,\cdot}\in C^\infty\hsparen{\R^d,\R}$, and
\begin{equation}\llabel{source-regularity}
 \textstyle \sup_{r\in\hsopenclosed{0,T},\,x\in\R^d}
 \hsabs{\hsparen{\partial^\alpha\hsbrackets{\mathbf k_\ell\hsparen{r,\cdot}}}\hsparen{x}}<\infty\dott
\end{equation}}
\argument{
 \cref{set:rec:data.eq:rec:data-smoothness}; \cref{set:rec:data.eq:rec:picard}; \lref{source}; \lref{source-regularity};
 the assumption that $\varphi\in C^\infty\hsparen{\R^d,\R}$;
 \cref{lem:analytic:heat-differentiation}
 (applied with $h\curvearrowleft\varphi$, $k\curvearrowleft\mathbf k_\ell$,
 $u\curvearrowleft v_{\ell+1}$ in the notation of \cref{lem:analytic:heat-differentiation});
}{that for all $\alpha\in\hsparen{\N_0}^d$ it holds that
$\hsparen{\hsbrackets{0,T}\times\R^d\ni\hsparen{t,x}\mapsto
 \hsparen{\partial^\alpha\hsbrackets{v_{\ell+1}\hsparen{t,\cdot}}}\hsparen{x}\in\R}
 \in C\hsparen{\hsbrackets{0,T}\times\R^d,\R}$ and
\begin{equation}\llabel{smoothness-successor}
 \textstyle \sup_{s\in\hsbrackets{0,T},\,x\in\R^d}\hsabs{\hsparen{\partial^\alpha\hsbrackets{v_{\ell+1}\hsparen{s,\cdot}}}\hsparen{x}}<\infty\dott
\end{equation}}
\argument{
 \lref{smoothness-successor};
}{that for all $j\in\N_0$ with the property that for all $\beta\in\hsparen{\N_0}^d$ it holds that
$\hsparen{\hsbrackets{0,T}\times\R^d\ni\hsparen{t,x}\mapsto
 \hsparen{\partial^\beta\hsbrackets{v_j\hsparen{t,\cdot}}}\hsparen{x}\in\R}
 \in C\hsparen{\hsbrackets{0,T}\times\R^d,\R}$ and
$\sup_{s\in\hsbrackets{0,T},\,x\in\R^d}
 \hsabs{\hsparen{\partial^\beta\hsbrackets{v_j\hsparen{s,\cdot}}}\hsparen{x}}<\infty$
we have for all $\alpha\in\hsparen{\N_0}^d$ that
$\hsparen{\hsbrackets{0,T}\times\R^d\ni\hsparen{t,x}\mapsto
 \hsparen{\partial^\alpha\hsbrackets{v_{j+1}\hsparen{t,\cdot}}}\hsparen{x}\in\R}
 \in C\hsparen{\hsbrackets{0,T}\times\R^d,\R}$ and
\begin{equation}\llabel{induction-step}
 \textstyle \sup_{s\in\hsbrackets{0,T},\,x\in\R^d}
 \hsabs{\hsparen{\partial^\alpha\hsbrackets{v_{j+1}\hsparen{s,\cdot}}}\hsparen{x}}<\infty\dott
\end{equation}}
\argument{
 \lref{smoothness-base}; \lref{induction-step};
 induction;
}{\lref{smoothness-claim}\dott}
\startnewargseq
\argument{
 \lref{smoothness-claim};
}{\lref{smoothness}\dott}
\startnewargseq
\argument{
 \cref{set:rec:data.eq:rec:data-smoothness}; \cref{set:rec:data.eq:rec:data-spatial}; \cref{set:rec:data.eq:rec:picard};
 \lref{source}; \lref{smoothness-claim};
 the assumption that $\Phi\in C\hsparen{\hsbrackets{0,T}\times\R^d\times\R^{d+1},\R}$;
 the assumption that for all $s\in\hsbrackets{0,T}$ it holds that
 $\Phi\hsparen{s,\cdot,\cdot}\in C^\infty\hsparen{\R^{2d+1},\R}$;
 the assumption that $\varphi\in C^\infty\hsparen{\R^d,\R}$;
 the chain rule;
 \cref{lem:analytic:heat-differentiation}
 (applied for every $j\in\N$ with $h\curvearrowleft\varphi$,
 $k\curvearrowleft\mathbf k_{j-1}$, $u\curvearrowleft v_j$
 in the notation of \cref{lem:analytic:heat-differentiation});
 \cref{lem:analytic:heat-contraction}
 (applied with $m\curvearrowleft d$, $h\curvearrowleft\grad[x]{\varphi}$
 in the notation of \cref{lem:analytic:heat-contraction});
 \cref{lem:analytic:heat-h.gradient} in \cref{lem:analytic:heat-h}
 (applied for every $j\in\N$, $s\in\hsopenclosed{0,T}$, $r\in\hsparen{0,\infty}$ with
 $h\curvearrowleft\mathbf k_{j-1}\hsparen{s,\cdot}$,
 $t\curvearrowleft r$ in the notation of \cref{lem:analytic:heat-h});
 the triangle inequality;
 the fact that for all $t\in\hsbrackets{0,T}$ it holds that
 $\int_0^t\hsparen{\pi\hsparen{t-s}}^{-1/2}\dd s=2\hsparen{t/\pi}^{1/2}$;
}{that for all $j\in\N$, $t\in\hsbrackets{0,T}$ it holds that
\begin{equation}\llabel{region-estimates}
 \supnorm{v_j\hsparen{t,\cdot}}_\infty\le G_0+tB
 \qquad\text{and}\qquad
 \supnorm{\hsparen{\grad[x]{v_j}}\hsparen{t,\cdot}}_\infty
 \le G_1+2\hsparen{t/\pi}^{1/2}B\dott
\end{equation}}
\argument{
 \lref{region-estimates};
 the fact that $B\ge0$;
}{\lref{region}\dott}
\startnewargseq
\argument{
 \lref{eq:rec:coefficients};
 the assumption that for all $a\in\R$, $q\in\R^d$ it holds that
 $\mathsf Q\hsparen{a,q}=\hsparen{\hsparen{1-\iota}a,q}$;
 the chain rule;
 Schwarz's theorem;
}{\lref{flux}\dott}
\startnewargseq
\argument{
 \cref{set:rec:data.eq:rec:data-smoothness}; \cref{set:rec:data.eq:rec:data-spatial}; \cref{set:rec:data.eq:rec:clampedH};
 the assumption that $\sup_{t\in\hsbrackets{0,T},\,\xi\in\R^d}
 \lipconstant\hsparen{\Phi\hsparen{t,\xi,\cdot}}\le L_1$;
 the assumption that $\iota\in\hsset{0,1}$;
 the assumption that $\lipconstant\hsparen{\mathfrak C}\le3$;
 the assumption that for all $w\in\R^{d+1}$ it holds that $\hsabs{\mathfrak C\hsparen{w}}\le2R$;
 the assumption that $\mathfrak K=1+\sup_{t\in\hsbrackets{0,T},\,\xi\in\R^d,\,w\in\R^{d+1},\,\hsabs{w}\le2R}
 \operatornorm{\hsparen{\partial_w\grad[\hsparen{x,w}]{\Phi}}\hsparen{t,\xi,w}}_{\op}$;
 the mean value theorem;
 the triangle inequality;
}{that for all $t\in\hsbrackets{0,T}$, $\xi\in\R^d$, $x,y\in\R^{d+1}$ it holds that
\begin{equation}\llabel{coefficient-estimates}
\begin{gathered}
 \hsabs{H\hsparen{t,\xi,x}}\le B+L_2+\hsparen{1+4R}L_1
 \\
 \text{and}\qquad
 \hsabs{H\hsparen{t,\xi,x}-H\hsparen{t,\xi,y}}
 \le3\hsbrackets[\big]{3L_1+\hsparen{2+4R}\hsparen{\mathfrak K-1}}\hsabs{x-y}\dott
\end{gathered}
\end{equation}}
\argument{
 \lref{coefficient-estimates};
 the fact that $B,L_1,L_2,R\in\hsclosedopen{0,\infty}$;
 the fact that $\mathfrak K\ge1$;
}{\lref{coefficient}\dott}
\end{aproof}

\subsection{Admissible sampling modules}\label{sec:rec:modules}
\begin{athm}{setting}{set:rec:modules}
Assume \cref{set:rec:data}, let $A_0,A_1,A_2\in\hsclosedopen{1,\infty}$,
$n\in\N$, $\theta\in\hsparen{0,1}$, $A_3\in\hsbrackets{0,A_1}$,
for every $t\in\hsbrackets{0,T}$ let $\mathcal A_t\colon\R^d\times\Omega\to\R^{d+1}$ and
$\mathcal E_t\colon\R^d\times\R^d\times\Omega\to\R^{d+1}$ be functions,
assume that
$\hsbrackets{0,T}\times\R^d\times\Omega\ni\hsparen{t,x,\omega}\mapsto
\mathcal A_t\hsparen{x,\omega}\in\R^{d+1}$ and
$\hsbrackets{0,T}\times\R^d\times\R^d\times\Omega\ni\hsparen{t,x,y,\omega}\mapsto
\mathcal E_t\hsparen{x,y,\omega}\in\R^{d+1}$ are measurable,
assume for all $t\in\hsbrackets{0,T}$, $x\in\R^d$ that
\begin{equation}\llabel{eq:rec:heat-interface-state}
 \E\hsbrackets{\mathcal A_t\hsparen{x}}
 =\hsparen{\hsparen{\heatP_t\varphi}\hsparen{x},\hsparen{\heatP_t\grad{\varphi}}\hsparen{x}}
 \qquad\text{and}\qquad
 \LpNorm{\mathcal A_t\hsparen{x}}_{L^2\hsparen{\Prob;\R^{d+1}}}\le A_0,
\end{equation}
assume for all $t\in\hsopenclosed{0,T}$, $x,y\in\R^d$ that
$\mathcal E_0\hsparen{x,y}=0$,
\begin{equation}\llabel{eq:rec:heat-interface-mark}
 \E\hsbrackets{\mathcal E_t\hsparen{x,y}}
 =\sqrt t\,\hsparen{\hsparen{\mathbb{D}_y\heatP_t\varphi}\hsparen{x},\hsparen{\mathbb{D}_y\heatP_t\grad{\varphi}}\hsparen{x}},
 \qquad\text{and}\qquad
 \LpNorm{\mathcal E_t\hsparen{x,y}}_{L^2\hsparen{\Prob;\R^{d+1}}}\le2^{-1/2}A_0\hsabs{y},
\end{equation}
let $N\in\mathcal S$ satisfy $\Prob\hsparen{N}=0$,
assume for all $t\in\hsbrackets{0,T}$, $x\in\R^d$, $\omega\in\Omega\backslash N$ that
$\R^d\ni y\mapsto\mathcal E_t\hsparen{x,y,\omega}\in\R^{d+1}$ is linear,
for every $j\in\N$, $t\in\hsbrackets{0,T}$, $x\in\R^d$ let
$\mathsf S_j^{t,x}\colon\hsparen{\R^{d+1}}^\Omega\to\hsparen{\R^d\times\R^{d+1}}^\Omega$ be a function,
assume for all $j\in\hsset{1,2,\ldots,n}$, $t\in\hsbrackets{0,T}$, $x\in\R^d$
and all measurable $X\colon\Omega\to\R^{d+1}$ with
$\LpNorm{X}_{L^{2-\theta\hsparen{j-1}/n}\hsparen{\Prob;\R^{d+1}}}\le A_2$ that
\begin{equation}\llabel{eq:rec:sampler-interface}
 \E\hsbrackets{\mathsf S_j^{t,x}\hsparen{X}}=H\hsparen{t,x,\E\hsbrackets{X}}
 \qquad\text{and}\qquad
 \LpNorm{\mathsf S_j^{t,x}\hsparen{X}}_{L^{2-\theta j/n}\hsparen{\Prob;\R^d\times\R^{d+1}}}\le A_1,
\end{equation}
assume for all $j\in\hsset{1,2,\ldots,n}$ and all measurable
$X\colon\hsbrackets{0,T}\times\R^d\times\Omega\to\R^{d+1}$ that
$\hsbrackets{0,T}\times\R^d\times\Omega\ni\hsparen{t,x,\omega}\mapsto
\hsparen{\mathsf S_j^{t,x}\hsparen{X\hsparen{t,x,\cdot}}}\hsparen{\omega}\in\R^d\times\R^{d+1}$ is measurable,
assume for every $j\in\hsset{1,2,\ldots,n}$, every sigma-algebra $\mathcal G\subseteq\mathcal S$,
every \RV\ $\hsparen{Y,W}\colon\Omega\to\hsbrackets{0,T}\times\R^d$,
and every $\hsparen{\mathcal B\hsparen{\hsbrackets{0,T}\times\R^d}\otimes\mathcal G}$-measurable
$X\colon\hsbrackets{0,T}\times\R^d\times\Omega\to\R^{d+1}$,
$O\colon\hsbrackets{0,T}\times\R^d\times\Omega\to\R^d\times\R^{d+1}$
with the property that $\sigma\hsparen{Y,W}$ and $\mathcal G$ are independent
and with the property that for all $t\in\hsbrackets{0,T}$, $x\in\R^d$ it holds that
$O\hsparen{t,x,\cdot}=\mathsf S_j^{t,x}\hsparen{X\hsparen{t,x,\cdot}}$ and
$\LpNorm{X\hsparen{t,x,\cdot}}_{L^{2-\theta\hsparen{j-1}/n}\hsparen{\Prob;\R^{d+1}}}\le A_2$ that
\begin{equation}\llabel{eq:conditionalsampler}
\begin{gathered}
 \Prob\hsparen[\big]{\E\hsbrackets{O\hsparen{Y,W}\mid Y,W}
 =H\hsparen[\big]{Y,W,\E\hsbrackets{X\hsparen{Y,W}\mid Y,W}}}=1
 \\
 \text{and}\qquad
 \Prob\hsparen{\E\hsbrackets{\hsabs{O\hsparen{Y,W}}^{2-\theta j/n}\mid Y,W}\le\hsparen{A_1}^{2-\theta j/n}}=1,
\end{gathered}
\end{equation}
let $\mathbb I\subseteq\Theta\times\N\times\hsset{0,1}$,
let $\mathbb J\subseteq\Theta\times\N\times\hsset{0,1}$,
assume that $\sigma\hsparen{\xi_{k,b}^{\eta}\colon\hsparen{\eta,k,b}\in\mathbb I}$ and
$\sigma\hsparen{\xi_{k,b}^{\eta}\colon\hsparen{\eta,k,b}\in\mathbb J}$ are independent,
for every $j\in\N$ let
$\mathbb{V}_j\colon\hsbrackets{0,T}\times\R^d\times\R^d\times\Omega\to\hsparen{\N_0}^{\N}$ be a function and let
$\mathsf L_j\colon\hsbrackets{0,T}\times\R^d\times\R^d\times\Omega\to\N_0\cup\hsset{\infty}$ satisfy
for all $t\in\hsbrackets{0,T}$, $x,y\in\R^d$, $\omega\in\Omega$ that
\begin{equation}\llabel{eq:rec:sequence-length}
 \mathsf L_j\hsparen{t,x,y,\omega}
 =\sup\hsparen{\hsset{0}\cup\hsset{r\in\N\colon
 \coord{\mathbb{V}_j\hsparen{t,x,y,\omega}}{r}\ne0}},
\end{equation}
assume for all $j\in\hsset{1,2,\ldots,n}$, $t\in\hsbrackets{0,T}$, $x,y\in\R^d$ that
$\Omega\ni\omega\mapsto\mathbb{V}_j\hsparen{t,x,y,\omega}\in\hsparen{\N_0}^{\N}$ is
$\sigma\hsparen{\xi_{k,b}^{\eta}\colon\hsparen{\eta,k,b}\in\mathbb I}$-measurable,
assume for all $j\in\hsset{1,2,\ldots,n}$, $t\in\hsbrackets{0,T}$, $x,y\in\R^d$, $\omega\in\Omega\backslash N$ that
$\mathsf L_j\hsparen{t,x,y,\omega}<\infty$,
let $\mathbb{U}\colon\Omega\to\R$ be a \RV\ with
\begin{equation}\llabel{eq:rec:first-source-interface}
 \E\hsbrackets{\mathbb{U}}=\Phi\hsparen{0,0,0}
 \qquad\text{and}\qquad
 \LpNorm{\mathbb{U}}_{L^2\hsparen{\Prob;\R}}\le A_3,
\end{equation}
and assume that $\sigma\hsparen{\mathbb{U}}$ and
$\sigma\hsparen{\mathcal A_t\hsparen{x},\mathcal E_t\hsparen{x,y}\colon t\in\hsbrackets{0,T},\,x,y\in\R^d}$ are independent \cfload.
\end{athm}

\begin{athm}{proposition}{prop:rec:interface-realization}
Let $\hsparen{\Omega,\mathcal S,\Prob}$ be a probability space, let
$T\in\hsparen{0,\infty}$, $d\in\N$, $\mathfrak{C}\in\hsclosedopen{0,\infty}$,
$\varphi\in C^1\hsparen{\R^d,\R}$, let $\mathcal G\subseteq\mathcal S$ be a sigma-algebra,
let $X\colon\R^d\times\Omega\to\R^{d+1}$ be
$\hsparen{\mathcal B\hsparen{\R^d}\otimes\mathcal G}/\mathcal B\hsparen{\R^{d+1}}$-measurable,
assume for all $x\in\R^d$ that
\begin{equation}\llabel{eq:rec:initial-oracle}
 \E\hsbrackets{X\hsparen{x}}=\hsparen{\varphi\hsparen{x},\hsparen{\grad{\varphi}}\hsparen{x}}
 \qquad\text{and}\qquad
 \LpNorm{X\hsparen{x}}_{L^2\hsparen{\Prob;\R^{d+1}}}\le\mathfrak{C},
\end{equation}
let $\xi\colon\Omega\to\R^d$ be a standard normal \RV,
assume that $\sigma\hsparen{\xi}$ and $\mathcal G$ are independent,
and let $\mathcal A\colon\hsbrackets{0,T}\times\R^d\times\Omega\to\R^{d+1}$ and
$\mathcal E\colon\hsbrackets{0,T}\times\R^d\times\R^d\times\Omega\to\R^{d+1}$ satisfy
for all $t\in\hsbrackets{0,T}$, $x,y\in\R^d$ that
$\mathcal A\hsparen{t,x}=X\hsparen{x+\sqrt{2t}\,\xi}$ and
\begin{equation}\llabel{eq:initial-oracle-outputs}
 \mathcal E\hsparen{t,x,y}=\begin{cases}
  0&\colon t=0\\
  2^{-1/2}\hsinner{y,\xi}X\hsparen{x+\sqrt{2t}\,\xi}&\colon t>0\ifnocf.
 \end{cases}
\end{equation}
\cfload[.]
Then \cfadd{def:rec:directional}
\begin{enumerate}[label=(\roman*)]
\item\llabel{measurable} it holds that $\mathcal A$ and $\mathcal E$ are measurable,
\item\llabel{heat} it holds for all $t\in\hsbrackets{0,T}$, $x\in\R^d$ that
\begin{equation}\llabel{heat-state}
 \E\hsbrackets{\mathcal A\hsparen{t,x}}
 =\hsparen{\hsparen{\heatP_t\varphi}\hsparen{x},\hsparen{\heatP_t\grad{\varphi}}\hsparen{x}},
\end{equation}
\item\llabel{heat-bound} it holds for all $t\in\hsbrackets{0,T}$, $x\in\R^d$ that
$\LpNorm{\mathcal A\hsparen{t,x}}_{L^2\hsparen{\Prob;\R^{d+1}}}\le\mathfrak{C}$,
\item\llabel{mark} it holds for all $t\in\hsopenclosed{0,T}$, $x,y\in\R^d$ that
\begin{equation}\llabel{heat-mark}
 \E\hsbrackets{\mathcal E\hsparen{t,x,y}}
 =\sqrt t\,\hsparen{\hsparen{\mathbb{D}_y\heatP_t\varphi}\hsparen{x},\hsparen{\mathbb{D}_y\heatP_t\grad{\varphi}}\hsparen{x}},
\end{equation}
\item\llabel{mark-bound} it holds for all $t\in\hsbrackets{0,T}$, $x,y\in\R^d$ that
$\LpNorm{\mathcal E\hsparen{t,x,y}}_{L^2\hsparen{\Prob;\R^{d+1}}}\le2^{-1/2}\mathfrak{C}\hsabs{y}$, and
\item\llabel{linearity} it holds for all $t\in\hsbrackets{0,T}$, $x\in\R^d$, $\omega\in\Omega$ that
$\R^d\ni y\mapsto\mathcal E\hsparen{t,x,y,\omega}\in\R^{d+1}$ is linear.
\end{enumerate}
\cfout
\end{athm}
\begin{aproof}
\argument{
 \lref{eq:rec:initial-oracle}; Jensen's inequality;
}{that \llabel{bounded-mean}for all $x\in\R^d$ it holds that
$\hsabs{\hsparen{\varphi\hsparen{x},\hsparen{\grad{\varphi}}\hsparen{x}}}\le\mathfrak{C}$\dott}
\cfadd{def:rec:directional}
\argument{
 \lref{eq:rec:initial-oracle}; \lref{eq:initial-oracle-outputs}; \lref{bounded-mean};
 the assumption that $\varphi\in C^1\hsparen{\R^d,\R}$;
 the assumption that $X$ is $\hsparen{\mathcal B\hsparen{\R^d}\otimes\mathcal G}/\mathcal B\hsparen{\R^{d+1}}$-measurable;
 the assumption that $\xi$ is a standard normal \RV;
 the assumption that $\sigma\hsparen{\xi}$ and $\mathcal G$ are independent;
 \cref{lem:analytic:heat-h} (applied with
 $d\curvearrowleft d$, $T\curvearrowleft T$, $\mathcal F\curvearrowleft\mathcal S$,
 $G\curvearrowleft\xi$, $h\curvearrowleft\varphi$, $k\curvearrowleft0$, $m\curvearrowleft0$
 in the notation of \cref{lem:analytic:heat-h});
 \cref{lem:analytic:heat-h} (applied for every $v\in\R^d$ with
 $d\curvearrowleft d$, $T\curvearrowleft T$, $\mathcal F\curvearrowleft\mathcal S$,
 $G\curvearrowleft\xi$, $h\curvearrowleft\mathbb{D}_v\varphi$, $k\curvearrowleft0$, $m\curvearrowleft0$
 in the notation of \cref{lem:analytic:heat-h});
 Fubini's theorem;
}{\lref{heat,mark}\dott}

\startnewargseq
\argument{
 \lref{eq:initial-oracle-outputs};
 the assumption that $X$ is $\hsparen{\mathcal B\hsparen{\R^d}\otimes\mathcal G}/\mathcal B\hsparen{\R^{d+1}}$-measurable;
 the assumption that $\xi$ is a standard normal \RV;
}{\lref{measurable,linearity}\dott}
\startnewargseq
\argument{
 \lref{eq:rec:initial-oracle}; \lref{eq:initial-oracle-outputs};
 the assumption that $X$ is $\hsparen{\mathcal B\hsparen{\R^d}\otimes\mathcal G}/\mathcal B\hsparen{\R^{d+1}}$-measurable;
 the assumption that $\sigma\hsparen{\xi}$ and $\mathcal G$ are independent;
 the fact that for all $y\in\R^d$ it holds that $\E\hsbrackets{\hsabs{\hsinner{y,\xi}}^2}=\hsabs{y}^2$;
 Fubini's theorem;
}{\lref{heat-bound,mark-bound}\dott}
\end{aproof}

\begin{athm}{lemma}{lem:rec:direct-first-step}
Assume \cref{set:rec:modules}, assume for all $t\in\hsbrackets{0,T}$, $x\in\R^d$, $w\in\R^{d+1}$ that
$\Phi\hsparen{t,x,w}=\Phi\hsparen{0,0,w}$,
let $e_0=\hsparen{1,0,\ldots,0}\in\R^{d+1}$,
and let $X\colon\hsbrackets{0,T}\times\R^d\times\Omega\to\R^{d+1}$ and
$Y\colon\hsbrackets{0,T}\times\R^d\times\R^d\times\Omega\to\R^{d+1}$
satisfy for all $t\in\hsbrackets{0,T}$, $x,y\in\R^d$ that
\begin{equation}\llabel{eq:rec:direct-first-step}
 X\hsparen{t,x}=\mathcal A_t\hsparen{x}+t\mathbb{U}e_0
 \qquad\text{and}\qquad
 Y\hsparen{t,x,y}=\mathcal E_t\hsparen{x,y}\ifnocf.
\end{equation}
\cfload[.]
Then \cfadd{def:rec:directional}
\begin{enumerate}[label=(\roman*)]
\item\llabel{means} it holds for all $t\in\hsbrackets{0,T}$, $x,y\in\R^d$ that
\begin{equation}\llabel{eq:rec:first-means}
 \E\hsbrackets{X\hsparen{t,x}}=z_1\hsparen{t,x}
 \qquad\text{and}\qquad
 \E\hsbrackets{Y\hsparen{t,x,y}}
 =\sqrt t\,\hsparen{\mathbb{D}_y\hsparen{z_1\hsparen{t,\cdot}}}\hsparen{x},
\end{equation}
\item\llabel{moments} it holds for all $t\in\hsbrackets{0,T}$, $x,y\in\R^d$ that
\begin{equation}\llabel{eq:rec:first-moments}
 \LpNorm{X\hsparen{t,x}}_{L^2\hsparen{\Prob;\R^{d+1}}}\le A_0+tA_3
 \qquad\text{and}\qquad
 \LpNorm{Y\hsparen{t,x,y}}_{L^2\hsparen{\Prob;\R^{d+1}}}\le2^{-1/2}A_0\hsabs{y},
\end{equation}
\item\llabel{measurability} it holds that $X$ and $Y$ are measurable,
\item\llabel{mark} it holds for all $t\in\hsbrackets{0,T}$, $x\in\R^d$, $\omega\in\Omega\backslash N$ that
$\R^d\ni y\mapsto Y\hsparen{t,x,y,\omega}\in\R^{d+1}$ is linear, and
\item\llabel{endpoints} it holds for all $x,y\in\R^d$ that
$X\hsparen{0,x}=\mathcal A_0\hsparen{x}$ and $Y\hsparen{0,x,y}=0$.
\end{enumerate}
\cfout
\end{athm}
\begin{aproof}
\argument{
 \cref{set:rec:data.eq:rec:data-smoothness}; \cref{set:rec:data.eq:rec:picard};
 the assumption that $\varphi\in C^\infty\hsparen{\R^d,\R}$;
 the assumption that for all $s\in\hsbrackets{0,T}$, $x\in\R^d$, $w\in\R^{d+1}$ it holds that
 $\Phi\hsparen{s,x,w}=\Phi\hsparen{0,0,w}$;
 \cref{lem:analytic:heat-differentiation} (applied with
 $d\curvearrowleft d$, $T\curvearrowleft T$, $h\curvearrowleft\varphi$,
 $k\curvearrowleft\hsparen{\hsopenclosed{0,T}\times\R^d\ni\hsparen{s,x}\mapsto\Phi\hsparen{0,0,0}\in\R}$,
 $u\curvearrowleft v_1$ in the notation of \cref{lem:analytic:heat-differentiation});
}{that for all $t\in\hsbrackets{0,T}$, $x\in\R^d$ it holds that
\begin{equation}\llabel{eq:first-lift}
 z_1\hsparen{t,x}
 =\hsparen{\hsparen{\heatP_t\varphi}\hsparen{x},\hsparen{\heatP_t\grad{\varphi}}\hsparen{x}}
 +t\Phi\hsparen{0,0,0}e_0\dott
\end{equation}}
\argument{
 \cref{set:rec:data.eq:rec:data-smoothness};
 \cref{set:rec:modules.eq:rec:heat-interface-state}; \cref{set:rec:modules.eq:rec:heat-interface-mark};
 \cref{set:rec:modules.eq:rec:first-source-interface};
 \lref{eq:rec:direct-first-step}; \lref{eq:first-lift};
 the assumption that $\varphi\in C^\infty\hsparen{\R^d,\R}$;
}{\lref{means}\dott}
\startnewargseq
\argument{
 \cref{set:rec:modules.eq:rec:heat-interface-state}; \cref{set:rec:modules.eq:rec:heat-interface-mark};
 \cref{set:rec:modules.eq:rec:first-source-interface}; \lref{eq:rec:direct-first-step};
 Minkowski's inequality;
}{\lref{moments}\dott}
\startnewargseq
\argument{
 \lref{eq:rec:direct-first-step};
 the assumption that
 $\hsbrackets{0,T}\times\R^d\times\Omega\ni\hsparen{t,x,\omega}\mapsto\mathcal A_t\hsparen{x,\omega}\in\R^{d+1}$ and
 $\hsbrackets{0,T}\times\R^d\times\R^d\times\Omega\ni\hsparen{t,x,y,\omega}\mapsto\mathcal E_t\hsparen{x,y,\omega}\in\R^{d+1}$
 are measurable;
 the assumption that $\mathbb{U}$ is a \RV;
}{\lref{measurability}\dott}
\startnewargseq
\argument{
 \lref{eq:rec:direct-first-step};
 the assumption that for all $t\in\hsbrackets{0,T}$, $x\in\R^d$, $\omega\in\Omega\backslash N$ it holds that
 $\R^d\ni y\mapsto\mathcal E_t\hsparen{x,y,\omega}\in\R^{d+1}$ is linear;
}{\lref{mark}\dott}
\startnewargseq
\argument{
 \cref{set:rec:modules.eq:rec:heat-interface-mark}; \lref{eq:rec:direct-first-step};
}{\lref{endpoints}\dott}
\end{aproof}

\subsection{Random states and directional marks}

\begin{athm}{setting}{set:rec:scheme}
Assume \cref{set:rec:modules}, let $\chi\in\hsset{0,1}$, $\mathbf{e}=\hsparen{1,0,\ldots,0}\in\R^{d+1}$,
assume for all $t\in\hsbrackets{0,T}$, $x\in\R^d$, $w\in\R^{d+1}$ with $\chi=1$ that
$\Phi\hsparen{t,x,w}=\Phi\hsparen{0,0,w}$,
let $\Xi=\hsparen{\R\times\hsparen{0,1}}^\N\times\hsparen{\R\times\hsparen{0,1}}^{\Theta\times\N}$,
for every $\vartheta\in\Theta$ let
$\boldsymbol{\xi}^\vartheta\colon\Omega\to\Xi$ satisfy
\begin{equation}\llabel{relative-seeds}
 \boldsymbol{\xi}^\vartheta
 =\hsparen[\big]{
 \hsparen{\hsparen{\xi_{k,0}^\vartheta,\xi_{k,1}^\vartheta}}_{k\in\N},
 \hsparen{\hsparen{\xi_{k,0}^{\hsparen{\vartheta,\gamma}},
 \xi_{k,1}^{\hsparen{\vartheta,\gamma}}}}_{\hsparen{\gamma,k}\in\Theta\times\N}}
\end{equation}
and let $\mathcal F^\vartheta=\sigma\hsparen{\xi_{k,b}^\eta\colon\hsparen{\eta,k,b}\in\mathfrak T_\vartheta\times\N\times\hsset{0,1}}$,
for every $\vartheta\in\Theta$ let $\mathscr P^\vartheta\subseteq\mathcal F^{\hsparen{\vartheta,1}}$ be a sigma-algebra,
let $\mathscr Q^\vartheta=\sigma\hsparen{\xi_{k,b}^\eta\colon
 \hsparen{\eta,k,b}\in\hsparen{\bigcup_{i=1}^\infty\mathfrak T_{\hsparen{\vartheta,1,0,i}}}\times\N\times\hsset{0,1}}$,
and assume that $\mathscr P^\vartheta$ and $\mathscr Q^\vartheta$ are independent,
let $\mathbf{Y}\colon\hsbrackets{0,T}\times\R^d\times\Xi\to\R^{d+1}$,
$\mathcal Z\colon\hsbrackets{0,T}\times\R^d\times\R^d\times\Xi\to\R^{d+1}$, and
$\boldsymbol{\mathsf F}\colon\Xi\to\R$ be measurable,
for every $j\in\hsset{1,2,\ldots,n}$ let
$\boldsymbol{\mathsf K}_j\colon\hsbrackets{0,T}\times\R^d\times\hsparen{\R^{d+1}}^\N\times\Xi\to\R^d\times\R^{d+1}$
and $\mathsf{Query}_j\colon\hsbrackets{0,T}\times\R^d\times\R^d\times\Xi\to\hsparen{\N_0}^\N$
be measurable,
assume for all $j\in\hsset{1,2,\ldots,n}$, $t\in\hsbrackets{0,T}$, $x,y\in\R^d$, $z\in\Xi$,
$a=\hsparen{a_1,a_2,\ldots},b=\hsparen{b_1,b_2,\ldots}\in\hsparen{\R^{d+1}}^\N$,
$\rho=\hsparen{\rho_1,\rho_2,\ldots}\in\hsparen{\N_0}^\N$
with $\rho=\mathsf{Query}_j\hsparen{t,x,y,z}$ and
$\forall\,r\in\hsset{q\in\N\colon \rho_q>0}\colon a_{\rho_r}=b_{\rho_r}$ that
\begin{equation}\llabel{sampler-request-dependence}
 \boldsymbol{\mathsf K}_j\hsparen{t,x,a,z}
 =\boldsymbol{\mathsf K}_j\hsparen{t,x,b,z},
\end{equation}
for\footnote{Note that for all
$\alpha,\beta\in\hsparen{0,\infty}$, $D\in\mathcal B\hsparen{\R}$ it holds that
$\operatorname{Beta}\hsparen{\alpha,\beta}\hsparen{D}
=\frac{\Gamma\hsparen{\alpha+\beta}}{\Gamma\hsparen{\alpha}\Gamma\hsparen{\beta}}
\int_0^1\mathbf1_D\hsparen{t}t^{\alpha-1}\hsparen{1-t}^{\beta-1}\dd t$
(beta distribution).} every $\vartheta\in\Theta$ let $V^\vartheta\colon\Omega\to\hsparen{0,1}$ be an $\mathcal F^\vartheta$-measurable \RV\ with
$\hsparen{V^\vartheta}_*\hsparen{\Prob}=\operatorname{Beta}\hsparen{1/2,1/2}$
and let $\mathfrak G^\vartheta\colon\Omega\to\R^d$ be an $\mathcal F^\vartheta$-measurable standard normal \RV,
assume that for every $j\in\hsset{1,2,\ldots,n}$, $\vartheta\in\Theta$, $t\in\hsbrackets{0,T}$, $x\in\R^d$
and every measurable $X=\hsparen{X_1,X_2,\ldots}\colon\Omega\to\hsparen{\R^{d+1}}^\N$
with $\LpNorm{X_1}_{L^{2-\theta\hsparen{j-1}/n}\hsparen{\Prob;\R^{d+1}}}\le A_2$,
with the property that $X_1,X_2,\ldots$ are \iid,
and with the property that $\sigma\hsparen{X_i\colon i\in\N}$ and $\mathscr P^\vartheta$ are independent we have that
\begin{equation}\llabel{coefficient-seed-realization}
 \hsparen{\boldsymbol{\mathsf K}_j\hsparen{t,x,X,\boldsymbol{\xi}^{\hsparen{\vartheta,1}}}}_*\hsparen{\Prob}
 =\hsparen{\mathsf S_j^{t,x}\hsparen{X_1}}_*\hsparen{\Prob},
\end{equation}
assume for all $\vartheta\in\Theta$, $t\in\hsbrackets{0,T}$, $x,y\in\R^d$ that
$\hsparen{\boldsymbol{\mathsf F}\hsparen{\boldsymbol{\xi}^\vartheta}}_*\hsparen{\Prob}=\hsparen{\mathbb U}_*\hsparen{\Prob}$,
\begin{equation}\llabel{addressed-observation-laws}
 \hsparen{\mathbf{Y}\hsparen{t,x,\boldsymbol{\xi}^\vartheta}}_*\hsparen{\Prob}
 =\hsparen{\mathcal A_t\hsparen{x}}_*\hsparen{\Prob},\qquad\text{and}\qquad
 \hsparen{\mathcal Z\hsparen{t,x,y,\boldsymbol{\xi}^\vartheta}}_*\hsparen{\Prob}
 =\hsparen{\mathcal E_t\hsparen{x,y}}_*\hsparen{\Prob},
\end{equation}
assume for all $\vartheta\in\Theta$ that $V^\vartheta$, $\mathfrak G^\vartheta$, and
$\hsparen{\xi_{k,b}^\eta}_{\hsparen{\eta,k,b}\in\hsparen{\mathfrak T_\vartheta\backslash\hsset{\vartheta}}\times\N\times\hsset{0,1}}$
are independent,
assume for all $\vartheta\in\Theta$, $t\in\hsbrackets{0,T}$, $x\in\R^d$, $\omega\in\Omega\backslash N$ that
$\R^d\ni y\mapsto\mathcal Z\hsparen{t,x,y,\boldsymbol{\xi}^\vartheta\hsparen{\omega}}\in\R^{d+1}$ is linear,
for every $j\in\hsset{0,1,\ldots,n}$, $\vartheta\in\Theta$ let
$Y_j^\vartheta\colon\hsbrackets{0,T}\times\R^d\times\Omega\to\R^{d+1}$ and
$Z_j^\vartheta\colon\hsbrackets{0,T}\times\R^d\times\R^d\times\Omega\to\R^{d+1}$ be functions,
assume for all $\vartheta\in\Theta$ that $Y_0^\vartheta=0$ and $Z_0^\vartheta=0$,
assume for all $j\in\hsset{1,2,\ldots,n}$, $\vartheta\in\Theta$, $x,y\in\R^d$ that
$Y_j^\vartheta\hsparen{0,x}=\mathbf{Y}\hsparen{0,x,\boldsymbol{\xi}^{\hsparen{\vartheta,0}}}$
and $Z_j^\vartheta\hsparen{0,x,y}=0$,
for every $\vartheta\in\Theta$ let
$X^\vartheta\colon\hsbrackets{0,T}\times\R^d\times\Omega\to\R^d$ satisfy for all
$t\in\hsopenclosed{0,T}$, $x\in\R^d$ that
$X^\vartheta\hsparen{t,x}=x+\hsbrackets{2t\hsparen{1-V^\vartheta}}^{1/2}\mathfrak G^\vartheta$,
for every $j\in\hsset{1,2,\ldots,n}$, $\vartheta\in\Theta$ let
$\mathfrak B_{j-1}^\vartheta\colon\hsopenclosed{0,T}\times\R^d\times\Omega\to\R^d$ and
$\mathfrak R_{j-1}^\vartheta\colon\hsopenclosed{0,T}\times\R^d\times\Omega\to\R^{d+1}$
satisfy for all $t\in\hsopenclosed{0,T}$, $x\in\R^d$ that
\begin{equation}\llabel{coefficient-evaluation}
 \begin{aligned}
 \hsparen{\mathfrak B_{j-1}^\vartheta\hsparen{t,x},\mathfrak R_{j-1}^\vartheta\hsparen{t,x}}=\boldsymbol{\mathsf K}_j\hsparen[\big]{tV^\vartheta,X^\vartheta\hsparen{t,x},
 \hsparen[\big]{Y_{j-1}^{\hsparen{\vartheta,1,0,i}}\hsparen{tV^\vartheta,X^\vartheta\hsparen{t,x}}}_{i\in\N},
 \boldsymbol{\xi}^{\hsparen{\vartheta,1}}}
 \end{aligned}
\end{equation}
and let $\mathbf{Q}_{j-1}^\vartheta\colon\hsopenclosed{0,T}\times\R^d\times\Omega\to\R^{d+1}$ satisfy
for all $t\in\hsopenclosed{0,T}$, $x\in\R^d$ that
\begin{equation}\llabel{eq:rec:Q}
 \mathbf{Q}_{j-1}^\vartheta\hsparen{t,x}=\hsparen{tV^\vartheta}^{1/2}\mathfrak R_{j-1}^\vartheta\hsparen{t,x}
 +\mathsf Q\hsparen[\big]{Z_{j-1}^{\hsparen{\vartheta,2}}
 \hsparen{tV^\vartheta,X^\vartheta\hsparen{t,x},\mathfrak B_{j-1}^\vartheta\hsparen{t,x}}},
\end{equation}
\begingroup\setlength{\rightskip}{0pt plus 2em}%
assume for all $j\in\hsset{1,2,\ldots,n}$, $\vartheta\in\Theta$, $t\in\hsopenclosed{0,T}$, $x,y\in\R^d$ that
$\hsparen{\mathbf{Y}\hsparen{t,x,\boldsymbol{\xi}^{\hsparen{\vartheta,0}}},\mathcal Z\hsparen{t,x,y,\boldsymbol{\xi}^{\hsparen{\vartheta,0}}}}$ is $\mathcal F^{\hsparen{\vartheta,0}}$-measurable,
that $\hsparen{\mathfrak B_{j-1}^\vartheta\hsparen{t,x},\mathfrak R_{j-1}^\vartheta\hsparen{t,x}}$ is $\sigma\hsparen{V^\vartheta,\mathfrak G^\vartheta,\mathcal F^{\hsparen{\vartheta,1}}}$-measurable,
and that $Z_{j-1}^{\hsparen{\vartheta,2}}\hsparen{t,x,y}$ is $\mathcal F^{\hsparen{\vartheta,2}}$-measurable,
for every $j\in\hsset{1,2,\ldots,n}$, $\vartheta\in\Theta$ let
$\mathsf{Len}_j^\vartheta\colon\hsbrackets{0,T}\times\R^d\times\R^d\times\Omega\to\N_0\cup\hsset{\infty}$ satisfy
for all $t\in\hsbrackets{0,T}$, $x,y\in\R^d$, $\omega\in\Omega$ that
\begin{equation}\llabel{addressed-sequence-length}
 \hsset[\big]{r\in\N\colon
  \coord{\mathsf{Query}_j\hsparen{t,x,y,\boldsymbol{\xi}^{\hsparen{\vartheta,1}}\hsparen{\omega}}}{r}>0}
 =\hsset{r\in\N\colon r\le\mathsf{Len}_j^\vartheta\hsparen{t,x,y,\omega}},
\end{equation}
\endgroup%
assume for all $j\in\hsset{1,2,\ldots,n}$, $\vartheta\in\Theta$ that
$\hsbrackets{0,T}\times\R^d\times\hsparen{\R^{d+1}}^\N\times\Omega\ni\hsparen{t,x,a,\omega}\mapsto
\boldsymbol{\mathsf K}_j\hsparen{t,x,a,\boldsymbol{\xi}^{\hsparen{\vartheta,1}}\hsparen{\omega}}\in\R^d\times\R^{d+1}$
is $\hsparen{\mathcal B\hsparen{\hsbrackets{0,T}\times\R^d}\otimes\mathcal B\hsparen{\R^{d+1}}^{\otimes\N}\otimes\mathscr P^\vartheta}$-measurable
and that $\hsbrackets{0,T}\times\R^{2d}\times\Omega\ni\hsparen{t,x,y,\omega}\mapsto
\mathsf{Query}_j\hsparen{t,x,y,\boldsymbol{\xi}^{\hsparen{\vartheta,1}}\hsparen{\omega}}\in\hsparen{\N_0}^\N$
is $\hsparen{\mathcal B\hsparen{\hsbrackets{0,T}\times\R^{2d}}\otimes\mathscr P^\vartheta}$-measurable,
assume for all $j\in\hsset{1,2,\ldots,n}$, $\vartheta\in\Theta$, $t\in\hsopenclosed{0,T}$, $x,y\in\R^d$
with $\hsparen{\chi=0}\lor\hsparen{j>1}$ that
\begin{equation}\llabel{eq:rec:Z}
 Y_j^\vartheta\hsparen{t,x}=\mathbf{Y}\hsparen{t,x,\boldsymbol{\xi}^{\hsparen{\vartheta,0}}}
 +\pi\hsbrackets{t\hsparen{1-V^\vartheta}}^{1/2}\mathbf{Q}_{j-1}^\vartheta\hsparen{t,x}
\end{equation}
and
\begin{equation}\llabel{eq:rec:D}
 Z_j^\vartheta\hsparen{t,x,y}=\mathcal Z\hsparen{t,x,y,\boldsymbol{\xi}^{\hsparen{\vartheta,0}}}
 +2^{-1/2}\pi\sqrt t\,\hsinner{y,\mathfrak G^\vartheta}\mathbf{Q}_{j-1}^\vartheta\hsparen{t,x},
\end{equation}
assume for all $\vartheta\in\Theta$, $t\in\hsbrackets{0,T}$, $x,y\in\R^d$ with $\chi=1$ that
$Y_1^\vartheta\hsparen{t,x}=\mathbf{Y}\hsparen{t,x,\boldsymbol{\xi}^{\hsparen{\vartheta,0}}}+t\boldsymbol{\mathsf F}\hsparen{\boldsymbol{\xi}^{\hsparen{\vartheta,1}}}\mathbf{e}$
and $Z_1^\vartheta\hsparen{t,x,y}=\mathcal Z\hsparen{t,x,y,\boldsymbol{\xi}^{\hsparen{\vartheta,0}}}$,
let $\mathsf{SeedRead}=\hsset{0}\times\Theta\times\N\times\hsset{0,1}$, let
\begin{equation}\llabel{local-decisions}
 \begin{aligned}
 \mathsf{Decision}={}&\mathsf{SeedRead}\cup\hsparen{\hsset{1}\times\N}\cup\hsparen{\hsset{2}\times\R^{d+1}}
 \cup\hsparen{\hsset{3}\times\R^{d+1}\times\R^{d+1}\times\R}\\
 &\cup\hsparen{\hsset{4}\times\hsparen{0,1}\times\R^d\times\R^{d+1}\times\R^{d+1}\times\hsparen{\N_0}^\N\times\hsparen{\R^d\times\R^{d+1}}},
 \end{aligned}
\end{equation}
for every $a=\hsparen{a_1,a_2,\ldots}\in\hsparen{\R^{d+1}}^\N$, $\omega\in\Omega$ let
$\mathsf{Reply}_{a,\omega}\colon\mathsf{Decision}\to\mathcal V_0\cup\mathcal V_1\cup\mathcal V_{d+1}$
satisfy for all $\eta\in\Theta$, $k,i\in\N$, $b\in\hsset{0,1}$, $u\in\mathsf{Decision}$ with $u_1\ge2$ that
\begin{equation}\llabel{local-replies}
 \mathsf{Reply}_{a,\omega}\hsparen{0,\eta,k,b}=\hsparen{\xi_{k,b}^\eta\hsparen{\omega}},\quad
 \mathsf{Reply}_{a,\omega}\hsparen{1,i}=a_i,\quad\text{and}\quad
 \mathsf{Reply}_{a,\omega}\hsparen{u}=\varnothing,
\end{equation}
for every $j\in\hsset{1,2,\ldots,n}$, $\vartheta\in\Theta$ let
$\mathsf{Decide}_j^\vartheta\colon\hsbrackets{0,T}\times\R^d\times\R^d\times\hsparen{\bigcup_{m=0}^\infty\mathcal V_m}\to\mathsf{Decision}$
and $\mathsf C_j^\vartheta\colon\hsbrackets{0,T}\times\R^d\times\R^d\times\hsparen{\R^{d+1}}^\N\times\Omega\to\N_0\cup\hsset{\infty}$ be functions,
assume for all $j\in\hsset{1,2,\ldots,n}$, $\vartheta\in\Theta$, $t,s\in\hsbrackets{0,T}$, $x,y,z\in\R^d$,
$a\in\hsparen{\R^{d+1}}^\N$, $\omega\in\Omega$, $\zeta_0,\zeta_1\in\Xi$, $\alpha,\beta\in\R^{d+1}$, $\rho=\hsparen{\rho_1,\rho_2,\ldots}\in\hsparen{\N_0}^\N$
with $s=tV^\vartheta\hsparen{\omega}$, $z=X^\vartheta\hsparen{t,x,\omega}$,
$\zeta_0=\boldsymbol{\xi}^{\hsparen{\vartheta,0}}\hsparen{\omega}$, $\zeta_1=\boldsymbol{\xi}^{\hsparen{\vartheta,1}}\hsparen{\omega}$,
$\alpha=\mathbf Y\hsparen{t,x,\zeta_0}$, $\beta=\mathcal Z\hsparen{t,x,y,\zeta_0}$, and $\rho=\mathsf{Query}_j\hsparen{s,z,y,\zeta_1}$
that there exist $q=\hsparen{q_1,q_2,\ldots}\in\mathsf{Decision}^\N$, $J\subseteq\N$ such that
$J=\hsset{r\in\N\colon q_r\in\hsset{1}\times\N}$,
that for all $r\in\N$ it holds that
\begin{equation}\llabel{local-seed-run}
 q_r=\mathsf{Decide}_j^\vartheta\hsparen[\bigg]{t,x,y,
 \mathop{\tupleconcat}\nolimits_{i=1}^{r-1}\mathsf{Reply}_{a,\omega}\hsparen{q_i}},
\end{equation}
that
\begin{equation}\llabel{local-seed-cost}
 \mathsf C_j^\vartheta\hsparen{t,x,y,a,\omega}
 =\sup_{m\in\N}\work\hsparen{\hsparen{\mathbf1_{\mathsf{SeedRead}}\hsparen{q_r}}_{r=1}^m},
\end{equation}
that for all $r\in J$ it holds that $q_r=\hsparen{1,\rho_{\#\hsparen{J\cap\hsbrackets{1,r}}}}$,
that
\begin{equation}\llabel{local-input-count}
 \sum_{r=1}^\infty\mathbf1_J\hsparen{r}=\begin{cases}
 0&\colon\hsparen{t=0}\lor\hsparen{\hsparen{\chi=1}\land\hsparen{j=1}}\\
 \mathsf{Len}_j^\vartheta\hsparen{s,z,y,\omega}&\colon\hsparen{t>0}\land\hsparen{\hsparen{\chi=0}\lor\hsparen{j>1}},
 \end{cases}
\end{equation}
and that for all $r\in\N$ with $\coord{q_r}{1}\ge2$ it holds that
\begin{equation}\llabel{local-seed-return}
 q_r=\begin{cases}
 \hsparen{2,\alpha}&\colon t=0\\
 \hsparen{3,\alpha,\beta,\boldsymbol{\mathsf F}\hsparen{\zeta_1}}&\colon\hsparen{t>0}\land\hsparen{\chi=1}\land\hsparen{j=1}\\
 \hsparen{4,V^\vartheta\hsparen{\omega},\mathfrak G^\vartheta\hsparen{\omega},\alpha,\beta,\rho,\boldsymbol{\mathsf K}_j\hsparen{s,z,a,\zeta_1}}
 &\colon\hsparen{t>0}\land\hsparen{\hsparen{\chi=0}\lor\hsparen{j>1}},
 \end{cases}
\end{equation}
and assume for all $j\in\hsset{1,2,\ldots,n}$, $\vartheta\in\Theta$, $t\in\hsbrackets{0,T}$, $x,y\in\R^d$,
$a\in\hsparen{\R^{d+1}}^\N$, $\omega\in\Omega\backslash N$ that
\begin{equation}\llabel{finite-local-counts}
 \max\hsset{\mathsf C_j^\vartheta\hsparen{t,x,y,a,\omega},\mathsf{Len}_j^\vartheta\hsparen{t,x,y,\omega}}<\infty\ifnocf.
\end{equation}
\cfload[.]
\end{athm}

\subsection{Moments on the full time interval}

\begin{athm}{lemma}{lem:rec:arcsine}
Let $\hsparen{\Omega,\mathcal F,\Prob}$ be a probability space and let
$V\colon\Omega\to\hsparen{0,1}$ be a \RV\ with
$V_*\hsparen{\Prob}=\operatorname{Beta}\hsparen{1/2,1/2}$ \cfload.
Then it holds for all $a\in\hsclosedopen{0,\infty}$ that
\begin{equation}
\E\hsbrackets{\exp\hsparen{-2a\hsparen{1-V}}}\le3\hsparen{1+a}^{-1/2}\llabel{eq:rec:laplace}\ifnocf.
\end{equation}
\cfout[.]
\end{athm}
\begin{aproof}
\argument{
 the assumption that $V_*\hsparen{\Prob}=\operatorname{Beta}\hsparen{1/2,1/2}$;
}{that for all $a\in\hsparen{0,\infty}$ it holds that
\begin{equation}
\llabel{eq:laplace-comparison}
\begin{aligned}
 \E\hsbrackets{\exp\hsparen{-2a\hsparen{1-V}}}
 &=\pi^{-1}\int_0^1\exp\hsparen{-2ar}\hsbrackets{r\hsparen{1-r}}^{-1/2}\dd r\\
 &\le\frac{\sqrt2}{\pi}\int_0^\infty\exp\hsparen{-2ar}r^{-1/2}\dd r+\exp\hsparen{-a}=\hsparen{\pi a}^{-1/2}+\exp\hsparen{-a}\dott
\end{aligned}
\end{equation}}
\argument{
 \lref{eq:laplace-comparison};
 the fact that for all $a\in\hsclosedopen{0,\infty}$ it holds that $\E\hsbrackets{\exp\hsparen{-2a\hsparen{1-V}}}\le1$;
 the fact that for all $a\in\hsparen{0,\infty}$ it holds that $\min\hsset{1,\hsparen{\pi a}^{-1/2}+\exp\hsparen{-a}}\le3\hsparen{1+a}^{-1/2}$;
}{\lref{eq:rec:laplace}\dott}
\end{aproof}

\begin{athm}{proposition}{prop:rec:moments}
Assume \cref{set:rec:scheme}, let $\mathfrak M,\lambda\in\hsparen{0,\infty}$ satisfy
$A_0+\pi A_1\hsparen{2\mathrm e\lambda}^{-1}
+\pi A_1\mathfrak M\hsparen{2\mathrm e\lambda}^{-1/2}\le\mathfrak M$
and
\begin{equation}\llabel{eq:rec:weight-selection-mark}
 2^{-1/2}A_0+\pi A_1\hsparen{\sqrt2\,\mathrm e\lambda}^{-1}
 +2^{-1/2}\sqrt3\,\pi A_1\mathfrak M T^{1/4}\lambda^{-1/4}\le\mathfrak M,
\end{equation}
for every $j\in\hsset{0,1,\ldots,n}$, $\vartheta\in\Theta$ let
$\mathsf W_j^\vartheta\colon\hsbrackets{0,T}\times\R^d\times\R^d\times\Omega\to\N_0\cup\hsset{\infty}$
be a function,
assume for all $\vartheta\in\Theta$ that $\mathsf W_0^\vartheta=0$,
assume for all $j\in\hsset{1,2,\ldots,n}$, $\vartheta\in\Theta$,
$t\in\hsbrackets{0,T}$, $x,y\in\R^d$, $\omega\in\Omega$
with $\hsparen{t=0}\lor\hsparen{\hsparen{\chi=1}\land\hsparen{j=1}}$ that
\begin{equation}\llabel{work-base}
 \mathsf W_j^\vartheta\hsparen{t,x,y,\omega}
 =\mathsf C_j^\vartheta\hsparen{t,x,y,\hsparen{0,0,\ldots},\omega},
\end{equation}
assume for all $j\in\hsset{1,2,\ldots,n}$, $\vartheta\in\Theta$,
$t\in\hsopenclosed{0,T}$, $x,y,z\in\R^d$, $s\in\R$, $\omega\in\Omega$,
$\rho=\hsparen{\rho_1,\rho_2,\ldots}\in\hsparen{\N_0}^\N$,
$\ell\in\N_0\cup\hsset{\infty}$
with $\hsparen{\chi=0}\lor\hsparen{j>1}$,
$s=tV^\vartheta\hsparen{\omega}$, $z=X^\vartheta\hsparen{t,x,\omega}$,
$\rho=\mathsf{Query}_j\hsparen{s,z,y,\boldsymbol{\xi}^{\hsparen{\vartheta,1}}\hsparen{\omega}}$,
and $\ell=\mathsf{Len}_j^\vartheta\hsparen{s,z,y,\omega}$ that
\begin{equation}\llabel{work-recursion}
 \mathsf W_j^\vartheta\hsparen{t,x,y,\omega}
 =\begin{cases}
  \begin{aligned}
  &\mathsf C_j^\vartheta\hsparen[\big]{t,x,y,
   \hsparen[\big]{Y_{j-1}^{\hsparen{\vartheta,1,0,i}}\hsparen{s,z,\omega}}_{i\in\N},\omega}\\
  &+\sum_{r=1}^{\ell}
   \mathsf W_{j-1}^{\hsparen{\vartheta,1,0,\rho_r}}\hsparen{s,z,0,\omega}
   +\mathsf W_{j-1}^{\hsparen{\vartheta,2}}
   \hsparen{s,z,\mathfrak B_{j-1}^\vartheta\hsparen{t,x,\omega},\omega}
  \end{aligned}
  &\colon\ell<\infty\\
  \infty&\colon\ell=\infty,
 \end{cases}
\end{equation}
assume $A_2=\mathfrak M\exp\hsparen{\lambda T}$,
and let $j\in\hsset{0,1,\ldots,n}$, $\vartheta\in\Theta$ \cfload.
Then
\begin{enumerate}[label=(\roman*)]
\item\llabel{existence} it holds that
$Y_j^\vartheta$ and $Z_j^\vartheta$ are measurable,
\item\llabel{termination} it holds for all $t\in\hsbrackets{0,T}$,
$x,e\in\R^d$, $\omega\in\Omega\backslash N$ that
$\mathsf W_j^\vartheta\hsparen{t,x,e,\omega}<\infty$,
\item\llabel{moments} it holds for all $t\in\hsbrackets{0,T}$, $e\in\R^d$ that
$\sup_{x\in\R^d}\LpNorm{Y_j^\vartheta\hsparen{t,x}}_{L^{2-\theta j/n}\hsparen{\Prob;\R^{d+1}}}
\le\mathfrak M\exp\hsparen{\lambda t}$
and
$\sup_{x\in\R^d}\LpNorm{Z_j^\vartheta\hsparen{t,x,e}}_{L^{2-\theta j/n}\hsparen{\Prob;\R^{d+1}}}
\le\mathfrak M\exp\hsparen{\lambda t}\hsabs{e}$,
and
\item\llabel{linearity} it holds for all $t\in\hsbrackets{0,T}$,
$x\in\R^d$, $\omega\in\Omega\backslash N$ that
$\R^d\ni e\mapsto Z_j^\vartheta\hsparen{t,x,e,\omega}\in\R^{d+1}$ is linear.
\end{enumerate}
\cfout
\end{athm}
\begin{aproof}
Throughout this proof let
\begin{equation}\llabel{measurable-depth-set}
 J=\hsset[\Bigg]{m\in\hsset{0,1,\ldots,n}\colon
 \hsbrackets[\bigg]{\begin{aligned}
 \forall\,\varrho\in\Theta,\,E\in\mathcal B\hsparen{\R^{d+1}}\colon
 &\hsparen{Y_m^\varrho}^{-1}\hsparen{E}
 \in\mathcal B\hsparen{\hsbrackets{0,T}\times\R^d}\otimes\mathcal F^\varrho\\
 &{}\land\hsparen{Z_m^\varrho}^{-1}\hsparen{E}
 \in\mathcal B\hsparen{\hsbrackets{0,T}\times\R^{2d}}\otimes\mathcal F^\varrho
 \end{aligned}}}\ifnocf.
\end{equation}
\cfload[.]
\startnewargseq
\argument{
 \cref{set:rec:scheme.relative-seeds};
 \cref{set:rec:scheme.coefficient-evaluation};
 \cref{set:rec:scheme.eq:rec:Q};
 \cref{set:rec:scheme.eq:rec:Z};
 \cref{set:rec:scheme.eq:rec:D};
 \lref{measurable-depth-set};
 the assumption that for all $\varrho\in\Theta$ it holds that
 $V^\varrho$ and $\mathfrak G^\varrho$ are $\mathcal F^\varrho$-measurable;
 the assumption that for all $\varrho\in\Theta$ it holds that $Y_0^\varrho=0$ and $Z_0^\varrho=0$;
 the assumption that for all $m\in\hsset{1,2,\ldots,n}$, $\varrho\in\Theta$, $x,y\in\R^d$ it holds that
 $Y_m^\varrho\hsparen{0,x}=\mathbf{Y}\hsparen{0,x,\boldsymbol{\xi}^{\hsparen{\varrho,0}}}$
 and $Z_m^\varrho\hsparen{0,x,y}=0$;
 the assumption that $\mathbf{Y}$, $\mathcal Z$, and $\boldsymbol{\mathsf F}$ are measurable;
 the assumption that for all $m\in\hsset{1,2,\ldots,n}$ it holds that $\boldsymbol{\mathsf K}_m$ is measurable;
 the assumption that for all $\varrho\in\Theta$, $t\in\hsopenclosed{0,T}$, $x\in\R^d$ it holds that
 $X^\varrho\hsparen{t,x}=x+\hsbrackets{2t\hsparen{1-V^\varrho}}^{1/2}\mathfrak G^\varrho$;
 the assumption that for all $\varrho\in\Theta$, $t\in\hsbrackets{0,T}$, $x,e\in\R^d$ with $\chi=1$ it holds that
 $Y_1^\varrho\hsparen{t,x}=\mathbf{Y}\hsparen{t,x,\boldsymbol{\xi}^{\hsparen{\varrho,0}}}
 +t\boldsymbol{\mathsf F}\hsparen{\boldsymbol{\xi}^{\hsparen{\varrho,1}}}\mathbf{e}$
 and $Z_1^\varrho\hsparen{t,x,e}=\mathcal Z\hsparen{t,x,e,\boldsymbol{\xi}^{\hsparen{\varrho,0}}}$;
 the fact that for all $\varrho\in\Theta$, $\eta\in\mathfrak T_\varrho$ it holds that
 $\mathcal F^\eta\subseteq\mathcal F^\varrho$;
}{that
\begin{equation}\llabel{measurable-depths}
 0\in J\qquad\text{and}\qquad
 \hsset{m+1\colon m\in J\cap\hsset{0,1,\ldots,n-1}}\subseteq J\dott
\end{equation}}
\argument{\lref{measurable-depth-set}; \lref{measurable-depths};
 induction
}{\lref{existence}\dott}
In the following let
\begin{equation}\llabel{address-law-depth-set}
 \mathbf J=\hsset[\Bigg]{m\in J\colon\hsbrackets[\bigg]{\begin{gathered}
 \forall\,\varrho,\eta\in\Theta,\,
 t\in\hsbrackets{0,T},\,x,e\in\R^d\colon\\
 \hsparen{Y_m^\varrho\hsparen{t,x},Z_m^\varrho\hsparen{t,x,e}}_*\hsparen{\Prob}
 =\hsparen{Y_m^\eta\hsparen{t,x},Z_m^\eta\hsparen{t,x,e}}_*\hsparen{\Prob}
 \end{gathered}}}\ifnocf.
\end{equation}
\cfload[.]
\startnewargseq
\argument{
 \cref{set:analytic:seeds.extensions};
 \cref{set:rec:scheme.relative-seeds};
 the assumption that $\xi_{k,b}^\varrho$, $\hsparen{\varrho,k,b}\in\Theta\times\N\times\hsset{0,1}$, are independent;
 the assumption that for all $\varrho\in\Theta$, $k\in\N$ it holds that
 $\xi_{k,0}^\varrho$ is a standard normal \RV\ and that
 $\xi_{k,1}^\varrho$ is a uniformly distributed \RV\ on $\hsparen{0,1}$;
 the assumption that for all $\varrho\in\Theta$ it holds that
 $\hsparen{V^\varrho}_*\hsparen{\Prob}=\operatorname{Beta}\hsparen{1/2,1/2}$
 and that $\mathfrak G^\varrho$ is a standard normal \RV;
 the assumption that for all $\varrho\in\Theta$ it holds that
 $V^\varrho$, $\mathfrak G^\varrho$, and
 $\hsparen{\xi_{k,b}^\eta}_{\hsparen{\eta,k,b}\in\hsparen{\mathfrak T_\varrho\backslash\hsset{\varrho}}\times\N\times\hsset{0,1}}$
 are independent;
}{that for all $\varrho\in\Theta$ it holds that
\begin{equation}\llabel{primitive-branch-law}
 \begin{aligned}
 \hsparen[\big]{V^\varrho,\mathfrak G^\varrho,
 \boldsymbol{\xi}^{\hsparen{\varrho,0}},
 \boldsymbol{\xi}^{\hsparen{\varrho,1}},
 \boldsymbol{\xi}^{\hsparen{\varrho,2}}}_*\hsparen{\Prob}=\hsparen{V^{\hsparen{0}},\mathfrak G^{\hsparen{0}}}_*\hsparen{\Prob}
 \otimes\hsparen[\big]{\hsparen{\boldsymbol{\xi}^{\hsparen{0}}}_*\hsparen{\Prob}}^{\otimes3}\dott
 \end{aligned}
\end{equation}}
\argument{
 \lref{primitive-branch-law};
 the assumption that $\mathbf Y$ is measurable;
 the assumption that for all $m\in\hsset{1,2,\ldots,n}$, $\varrho\in\Theta$, $x,e\in\R^d$ it holds that
 $Y_m^\varrho\hsparen{0,x}=\mathbf Y\hsparen{0,x,\boldsymbol{\xi}^{\hsparen{\varrho,0}}}$
 and $Z_m^\varrho\hsparen{0,x,e}=0$;
}{that for all $m\in\hsset{1,2,\ldots,n}$, $\varrho,\eta\in\Theta$, $x,e\in\R^d$ it holds that
\begin{equation}\llabel{zero-time-address-laws}
 \hsparen{Y_m^\varrho\hsparen{0,x},Z_m^\varrho\hsparen{0,x,e}}_*\hsparen{\Prob}
 =\hsparen{Y_m^\eta\hsparen{0,x},Z_m^\eta\hsparen{0,x,e}}_*\hsparen{\Prob}\dott
\end{equation}}
\argument{
 \lref{primitive-branch-law};
 the assumption that $\mathbf Y$, $\mathcal Z$, and $\boldsymbol{\mathsf F}$ are measurable;
 the assumption that for all $\varrho\in\Theta$, $t\in\hsbrackets{0,T}$, $x,e\in\R^d$ with $\chi=1$ it holds that
 $Y_1^\varrho\hsparen{t,x}=\mathbf Y\hsparen{t,x,\boldsymbol{\xi}^{\hsparen{\varrho,0}}}
 +t\boldsymbol{\mathsf F}\hsparen{\boldsymbol{\xi}^{\hsparen{\varrho,1}}}\mathbf e$
 and $Z_1^\varrho\hsparen{t,x,e}=\mathcal Z\hsparen{t,x,e,\boldsymbol{\xi}^{\hsparen{\varrho,0}}}$;
}{that for all $\varrho,\eta\in\Theta$, $t\in\hsbrackets{0,T}$, $x,e\in\R^d$ with $\chi=1$ it holds that
\begin{equation}\llabel{first-step-address-laws}
 \hsparen{Y_1^\varrho\hsparen{t,x},Z_1^\varrho\hsparen{t,x,e}}_*\hsparen{\Prob}
 =\hsparen{Y_1^\eta\hsparen{t,x},Z_1^\eta\hsparen{t,x,e}}_*\hsparen{\Prob}\dott
\end{equation}}
\argument{
 \cref{set:analytic:seeds.extensions};
 \cref{set:rec:scheme.relative-seeds};
 \cref{set:rec:scheme.coefficient-evaluation};
 \cref{set:rec:scheme.eq:rec:Q};
 \lref{measurable-depth-set}; \lref{address-law-depth-set}; \lref{primitive-branch-law};
 the assumption that $\mathbf Y$ and $\mathcal Z$ are measurable;
 the assumption that for all $\varrho\in\Theta$ it holds that $\mathscr P^\varrho$ and $\mathscr Q^\varrho$ are independent;
 the assumption that for all $m\in\hsset{1,2,\ldots,n}$, $\varrho\in\Theta$ it holds that
 $\hsbrackets{0,T}\times\R^d\times\hsparen{\R^{d+1}}^\N\times\Omega
 \ni\hsparen{s,y,a,\omega}\mapsto
 \boldsymbol{\mathsf K}_m\hsparen{s,y,a,\boldsymbol{\xi}^{\hsparen{\varrho,1}}\hsparen{\omega}}
 \in\R^d\times\R^{d+1}$
 is $\hsparen{\mathcal B\hsparen{\hsbrackets{0,T}\times\R^d}
 \otimes\mathcal B\hsparen{\R^{d+1}}^{\otimes\N}\otimes\mathscr P^\varrho}$-measurable;
 the assumption that for all $\varrho\in\Theta$, $t\in\hsopenclosed{0,T}$, $x\in\R^d$ it holds that
 $X^\varrho\hsparen{t,x}=x+\hsbrackets{2t\hsparen{1-V^\varrho}}^{1/2}\mathfrak G^\varrho$;
 Fubini's theorem;
}{that for all $m\in\mathbf J\cap\hsset{0,1,\ldots,n-1}$, $\varrho,\eta\in\Theta$,
 $t\in\hsopenclosed{0,T}$, $x,e\in\R^d$ it holds that
\begin{equation}\llabel{recursive-address-laws}
 \begin{aligned}
 &\hsparen[\big]{V^\varrho,\mathfrak G^\varrho,
 \mathbf Y\hsparen{t,x,\boldsymbol{\xi}^{\hsparen{\varrho,0}}},
 \mathcal Z\hsparen{t,x,e,\boldsymbol{\xi}^{\hsparen{\varrho,0}}},
 \mathbf Q_m^\varrho\hsparen{t,x}}_*\hsparen{\Prob}\\
 &=\hsparen[\big]{V^\eta,\mathfrak G^\eta,
 \mathbf Y\hsparen{t,x,\boldsymbol{\xi}^{\hsparen{\eta,0}}},
 \mathcal Z\hsparen{t,x,e,\boldsymbol{\xi}^{\hsparen{\eta,0}}},
 \mathbf Q_m^\eta\hsparen{t,x}}_*\hsparen{\Prob}\dott
 \end{aligned}
\end{equation}}
\argument{
 \cref{set:rec:scheme.eq:rec:Z}; \cref{set:rec:scheme.eq:rec:D};
 \lref{measurable-depth-set}; \lref{measurable-depths}; \lref{address-law-depth-set};
 \lref{zero-time-address-laws}; \lref{first-step-address-laws}; \lref{recursive-address-laws};
}{that
\begin{equation}\llabel{address-law-depths}
 \hsset{m+1\colon m\in\mathbf J\cap\hsset{0,1,\ldots,n-1}}\subseteq\mathbf J\dott
\end{equation}}
\argument{
 \lref{measurable-depths}; \lref{address-law-depth-set};
 the assumption that for all $\varrho\in\Theta$ it holds that $Y_0^\varrho=0$ and $Z_0^\varrho=0$;
}{that \llabel{address-law-base}$0\in\mathbf J$\dott}
\argument{\lref{address-law-depth-set}; \lref{address-law-depths}; \lref{address-law-base};
 induction;
}{that for all $m\in\hsset{0,1,\ldots,n}$, $\varrho,\eta\in\Theta$,
 $t\in\hsbrackets{0,T}$, $x,e\in\R^d$ it holds that
\begin{equation}\llabel{address-laws}
 \hsparen{Y_m^\varrho\hsparen{t,x},Z_m^\varrho\hsparen{t,x,e}}_*\hsparen{\Prob}
 =\hsparen{Y_m^\eta\hsparen{t,x},Z_m^\eta\hsparen{t,x,e}}_*\hsparen{\Prob}\dott
\end{equation}}
In the following for every $m\in\hsset{0,1,\ldots,n}$ let
\begin{equation}\llabel{weighted-envelope}
 \begin{aligned}
 \eta_m=\max\hsset[\Bigg]{&
 \sup_{t\in\hsbrackets{0,T},\,x\in\R^d,\,\varrho\in\Theta}
 \exp\hsparen{-\lambda t}\LpNorm{Y_m^\varrho\hsparen{t,x}}_{L^{2-\theta m/n}\hsparen{\Prob;\R^{d+1}}},\\
 &\sup_{t\in\hsbrackets{0,T},\,x\in\R^d,\,e\in\R^d\backslash\hsset{0},\,\varrho\in\Theta}
 \exp\hsparen{-\lambda t}\hsabs{e}^{-1}\LpNorm{Z_m^\varrho\hsparen{t,x,e}}_{L^{2-\theta m/n}\hsparen{\Prob;\R^{d+1}}}}\ifnocf.
 \end{aligned}
\end{equation}
\cfload[.]
\startnewargseq
\argument{
 \cref{set:rec:scheme.eq:rec:Q};
 \cref{set:rec:scheme.eq:rec:D};
 the assumption that for all $\varrho\in\Theta$ it holds that $Z_0^\varrho=0$;
 the assumption that for all $m\in\hsset{1,2,\ldots,n}$, $\varrho\in\Theta$, $x,e\in\R^d$ it holds that $Z_m^\varrho\hsparen{0,x,e}=0$;
 the assumption that for all $\varrho\in\Theta$, $t\in\hsbrackets{0,T}$, $x\in\R^d$, $\omega\in\Omega\backslash N$ it holds that
 $\R^d\ni e\mapsto\mathcal Z\hsparen{t,x,e,\boldsymbol{\xi}^\varrho\hsparen{\omega}}\in\R^{d+1}$ is linear;
 the assumption that for all $\varrho\in\Theta$, $t\in\hsbrackets{0,T}$, $x,e\in\R^d$ with $\chi=1$ it holds that
 $Z_1^\varrho\hsparen{t,x,e}=\mathcal Z\hsparen{t,x,e,\boldsymbol{\xi}^{\hsparen{\varrho,0}}}$;
}{that for all $m\in\hsset{0,1,\ldots,n}$, $\varrho\in\Theta$, $t\in\hsbrackets{0,T}$,
 $x,e,f\in\R^d$, $\alpha,\beta\in\R$, $\omega\in\Omega\backslash N$ it holds that
\begin{equation}\llabel{pointwise-linearity}
 Z_m^\varrho\hsparen{t,x,\alpha e+\beta f,\omega}
 =\alpha Z_m^\varrho\hsparen{t,x,e,\omega}
 +\beta Z_m^\varrho\hsparen{t,x,f,\omega}\dott
\end{equation}}
\argument{\lref{pointwise-linearity};
}{\lref{linearity}\dott}
\startnewargseq
\argument{
 \cref{set:rec:scheme.finite-local-counts}; \lref{work-base};
}{that for all $m\in\hsset{1,2,\ldots,n}$, $\varrho\in\Theta$, $t\in\hsbrackets{0,T}$,
 $x,e\in\R^d$, $\omega\in\Omega\backslash N$
 with $\hsparen{t=0}\lor\hsparen{\hsparen{\chi=1}\land\hsparen{m=1}}$ it holds that
\begin{equation}\llabel{nonrecursive-work}
 \mathsf W_m^\varrho\hsparen{t,x,e,\omega}
 =\mathsf C_m^\varrho\hsparen{t,x,e,\hsparen{0,0,\ldots},\omega}<\infty\dott
\end{equation}}
We claim that for all $m\in\hsset{0,1,\ldots,n}$, $\varrho\in\Theta$,
$t\in\hsbrackets{0,T}$, $x,e\in\R^d$, $\omega\in\Omega\backslash N$ it holds that
\begin{equation}\llabel{work-induction-claim}
 \mathsf W_m^\varrho\hsparen{t,x,e,\omega}<\infty.
\end{equation}
We prove \lref{work-induction-claim} by induction on $m\in\hsset{0,1,\ldots,n}$.
For the base case $m=0$:
\startnewargseq
\argument{
 the assumption that for all $\varrho\in\Theta$ it holds that $\mathsf W_0^\varrho=0$;
}{that for all $\varrho\in\Theta$, $t\in\hsbrackets{0,T}$, $x,e\in\R^d$,
 $\omega\in\Omega\backslash N$ it holds that
\begin{equation}\llabel{zero-work}
 \mathsf W_0^\varrho\hsparen{t,x,e,\omega}=0<\infty\dott
\end{equation}}
This proves \lref{work-induction-claim} in the base case $m=0$.
For the induction step we assume that there exists $\ell\in\hsset{0,1,\ldots,n-1}$
which satisfies for all $\varrho\in\Theta$, $t\in\hsbrackets{0,T}$, $x,e\in\R^d$,
$\omega\in\Omega\backslash N$ that
\begin{equation}\llabel{work-induction-hypothesis}
 \mathsf W_\ell^\varrho\hsparen{t,x,e,\omega}<\infty\ifnocf.
\end{equation}
\cfload[.]
\startnewargseq
\argument{
 \cref{set:rec:scheme.finite-local-counts}; \lref{work-recursion};
 \lref{nonrecursive-work}; \lref{work-induction-hypothesis};
 the assumption that $\chi\in\hsset{0,1}$;
 the assumption that for all $\varrho\in\Theta$, $\omega\in\Omega$ it holds that
 $V^\varrho\hsparen{\omega}\in\hsparen{0,1}$;
}{that for all $\varrho\in\Theta$, $t\in\hsbrackets{0,T}$, $x,e\in\R^d$,
 $\omega\in\Omega\backslash N$ it holds that
\begin{equation}\llabel{work-successor}
 \mathsf W_{\ell+1}^\varrho\hsparen{t,x,e,\omega}<\infty\dott
\end{equation}}
\argument{
 \lref{zero-work}; \lref{work-successor};
 induction;
}{\lref{work-induction-claim}\dott}
\startnewargseq
\argument{\lref{work-induction-claim};
}{\lref{termination}\dott}
We claim that for all $m\in\hsset{0,1,\ldots,n}$ it holds that
\begin{equation}\llabel{induction-claim}
 \eta_m\le\mathfrak M.
\end{equation}
We prove \lref{induction-claim} by induction on $m\in\hsset{0,1,\ldots,n}$.
For the base case $m=0$:
\startnewargseq
\argument{
 \lref{weighted-envelope};
 the assumption that for all $\varrho\in\Theta$ it holds that $Y_0^\varrho=0$ and $Z_0^\varrho=0$;
}{that
\begin{equation}\llabel{induction-base}
 \eta_0=0\le\mathfrak M\dott
\end{equation}}
This proves \lref{induction-claim} in the base case $m=0$.
For the induction step we assume that there exists $k\in\hsset{0,1,\ldots,n-1}$ which satisfies that
\begin{equation}\llabel{induction-hypothesis}
 \eta_k\le\mathfrak M\ifnocf.
\end{equation}
\cfload[.]
\startnewargseq
\argument{
 \cref{set:rec:modules.eq:rec:sampler-interface};
 \cref{set:rec:scheme.relative-seeds};
 \cref{set:rec:scheme.coefficient-seed-realization};
 \cref{set:rec:scheme.coefficient-evaluation};
 \lref{measurable-depths}; \lref{address-laws}; \lref{weighted-envelope}; \lref{induction-hypothesis};
 the assumption that $A_2=\mathfrak M\exp\hsparen{\lambda T}$;
 the assumption that for all $\varrho\in\Theta$ it holds that $\mathscr P^\varrho$ and $\mathscr Q^\varrho$ are independent;
 the assumption that for all $\varrho\in\Theta$ it holds that
 $\hsbrackets{0,T}\times\R^d\times\hsparen{\R^{d+1}}^\N\times\Omega
 \ni\hsparen{s,y,a,\omega}\mapsto
 \boldsymbol{\mathsf K}_{k+1}\hsparen{s,y,a,\boldsymbol{\xi}^{\hsparen{\varrho,1}}\hsparen{\omega}}
 \in\R^d\times\R^{d+1}$
 is $\hsparen{\mathcal B\hsparen{\hsbrackets{0,T}\times\R^d}
 \otimes\mathcal B\hsparen{\R^{d+1}}^{\otimes\N}\otimes\mathscr P^\varrho}$-measurable;
 the fact that for all $\varrho\in\Theta$, $s\in\hsbrackets{0,T}$, $y\in\R^d$,
 $E\in\mathscr P^\varrho$, $F\in\mathcal B\hsparen{\hsparen{\R^{d+1}}^\N}$ it holds that
 $\Prob\hsparen{E\cap
 \hsparen{Y_k^{\hsparen{\varrho,1,0,1}}\hsparen{s,y},
 Y_k^{\hsparen{\varrho,1,0,2}}\hsparen{s,y},\ldots}^{-1}\hsparen{F}}
 =\Prob\hsparen{E}
 \hsparen{\hsparen{Y_k^\varrho\hsparen{s,y}}_*\hsparen{\Prob}}^{\otimes\N}\hsparen{F}$;
 the fact that for all $\varrho\in\Theta$, $t\in\hsopenclosed{0,T}$, $x\in\R^d$,
 $E\in\mathcal F^{\hsparen{\varrho,1}}$,
 $F\in\mathcal B\hsparen{\hsopenclosed{0,T}\times\R^d}$ it holds that
 $\Prob\hsparen{E\cap\hsparen{tV^\varrho,X^\varrho\hsparen{t,x}}^{-1}\hsparen{F}}
 =\Prob\hsparen{E}\,\Prob\hsparen{\hsparen{tV^\varrho,X^\varrho\hsparen{t,x}}^{-1}\hsparen{F}}$;
}{that for all $\varrho\in\Theta$, $t\in\hsopenclosed{0,T}$, $x\in\R^d$ it holds that
\begin{equation}\llabel{eq:rec:coefficient-moments}
 \E\hsbrackets{\hsabs{\hsparen{\mathfrak B_k^\varrho\hsparen{t,x},\mathfrak R_k^\varrho\hsparen{t,x}}}^{2-\theta\hsparen{k+1}/n}
 \mid tV^\varrho,X^\varrho\hsparen{t,x}}
 \le\hsparen{A_1}^{2-\theta\hsparen{k+1}/n}\dott
\end{equation}}
\argument{
 \cref{set:rec:scheme.eq:rec:Q};
 \lref{measurable-depths}; \lref{weighted-envelope}; \lref{pointwise-linearity};
 \lref{induction-hypothesis}; \lref{eq:rec:coefficient-moments};
 the fact that for all $r\in\hsset{0,1,\ldots,n}$ it holds that $1<2-\theta\le2-\theta r/n\le2$;
 the assumption that for all $\varrho\in\Theta$, $t\in\hsopenclosed{0,T}$, $x\in\R^d$ it holds that
 $X^\varrho\hsparen{t,x}=x+\hsbrackets{2t\hsparen{1-V^\varrho}}^{1/2}\mathfrak G^\varrho$;
 the fact that for all $\varrho\in\Theta$, $t\in\hsopenclosed{0,T}$ it holds that $0<tV^\varrho<t$;
 the fact that for all $\varrho\in\Theta$, $t\in\hsopenclosed{0,T}$, $x\in\R^d$ it holds that
 $\mathfrak G^\varrho=\hsparen{X^\varrho\hsparen{t,x}-x}\hsbrackets{2\hsparen{t-tV^\varrho}}^{-1/2}$;
 the fact that for all $\varrho\in\Theta$, $t\in\hsopenclosed{0,T}$, $x\in\R^d$ it holds that
 $\sigma\hsparen{tV^\varrho,\mathfrak G^\varrho}=\sigma\hsparen{tV^\varrho,X^\varrho\hsparen{t,x}}$;
 the fact that for all $\varrho\in\Theta$, $E\in\mathcal F^{\hsparen{\varrho,2}}$,
 $F\in\sigma\hsparen{V^\varrho,\mathfrak G^\varrho,\mathcal F^{\hsparen{\varrho,1}}}$ it holds that
 $\Prob\hsparen{E\cap F}=\Prob\hsparen{E}\,\Prob\hsparen{F}$;
 the assumption that for all $\varrho\in\Theta$, $t\in\hsopenclosed{0,T}$, $x\in\R^d$ it holds that
 $\hsparen{\mathfrak B_k^\varrho\hsparen{t,x},\mathfrak R_k^\varrho\hsparen{t,x}}$ is
 $\sigma\hsparen{V^\varrho,\mathfrak G^\varrho,\mathcal F^{\hsparen{\varrho,1}}}$-measurable;
 the fact that $\operatornorm{\mathsf Q}_{\mathrm{op}}\le1$;
 conditional H\"older's inequality; Minkowski's inequality;
}{that for all $\varrho\in\Theta$, $t\in\hsopenclosed{0,T}$, $x\in\R^d$ it holds that
\begin{equation}\llabel{eq:rec:conditional-Q}
 \E\hsbrackets{\hsabs{\mathbf{Q}_k^\varrho\hsparen{t,x}}^{2-\theta\hsparen{k+1}/n}
 \mid tV^\varrho,\mathfrak G^\varrho}
 \le\hsparen{A_1}^{2-\theta\hsparen{k+1}/n}
 \hsparen{\hsparen{tV^\varrho}^{1/2}+\mathfrak M\exp\hsparen{\lambda tV^\varrho}}^{2-\theta\hsparen{k+1}/n}\dott
\end{equation}}
\argument{
 \cref{lem:rec:arcsine} (applied for every $\varrho\in\Theta$, $t\in\hsopenclosed{0,T}$ with
 $\mathcal F\curvearrowleft\mathcal S$, $V\curvearrowleft V^\varrho$,
 $a\curvearrowleft\lambda t$ in the notation of \cref{lem:rec:arcsine});
 the assumption that for all $\varrho\in\Theta$ it holds that
 $\hsparen{V^\varrho}_*\hsparen{\Prob}=\operatorname{Beta}\hsparen{1/2,1/2}$;
 the fact that $1<2-\theta\hsparen{k+1}/n\le2$;
 H\"older's inequality;
}{that for all $\varrho\in\Theta$, $t\in\hsopenclosed{0,T}$ it holds that
\begin{equation}\llabel{eq:time-discount-bound}
 \sqrt t\,\LpNorm{\exp\hsparen{-\lambda\hsparen{t-tV^\varrho}}}_{L^{2-\theta\hsparen{k+1}/n}\hsparen{\Prob;\R}}
 \le\sqrt{3t}\hsparen{1+\lambda t}^{-1/4}
 \le\sqrt3\,T^{1/4}\lambda^{-1/4}\dott
\end{equation}}
\argument{
 \cref{set:rec:modules.eq:rec:heat-interface-state};
 \cref{set:rec:modules.eq:rec:heat-interface-mark};
 \cref{set:rec:scheme.addressed-observation-laws};
 \cref{set:rec:scheme.eq:rec:Z};
 \cref{set:rec:scheme.eq:rec:D};
 \lref{eq:rec:conditional-Q}; \lref{eq:time-discount-bound};
 the assumption that for all $\varrho\in\Theta$ it holds that $\mathfrak G^\varrho$ is a standard normal \RV;
 the assumption that for all $\varrho\in\Theta$ it holds that $V^\varrho$ and $\mathfrak G^\varrho$ are independent;
 the fact that for all $r\in\hsparen{0,\infty}$ it holds that
 $r\exp\hsparen{-\lambda r}\le\hsparen{\mathrm e\lambda}^{-1}$
 and $\sqrt r\exp\hsparen{-\lambda r}\le\hsparen{2\mathrm e\lambda}^{-1/2}$;
 Minkowski's inequality; H\"older's inequality;
}{that for all $\varrho\in\Theta$, $t\in\hsopenclosed{0,T}$, $x\in\R^d$,
 $e\in\R^d\backslash\hsset{0}$ with $\hsparen{\chi=0}\lor\hsparen{k+1>1}$ it holds that
\begin{equation}\llabel{eq:rec:weighted-Z}
 \exp\hsparen{-\lambda t}\LpNorm{Y_{k+1}^\varrho\hsparen{t,x}}_{L^{2-\theta\hsparen{k+1}/n}\hsparen{\Prob;\R^{d+1}}}
 \le A_0+\pi A_1\hsparen{2\mathrm e\lambda}^{-1}
 +\pi A_1\mathfrak M\hsparen{2\mathrm e\lambda}^{-1/2}
\end{equation}
and
\begin{equation}\llabel{eq:rec:weighted-D}
 \begin{aligned}
 &\exp\hsparen{-\lambda t}\hsabs{e}^{-1}
 \LpNorm{Z_{k+1}^\varrho\hsparen{t,x,e}}_{L^{2-\theta\hsparen{k+1}/n}\hsparen{\Prob;\R^{d+1}}}\\
 &\le2^{-1/2}A_0+\pi A_1\hsparen{\sqrt2\mathrm e\lambda}^{-1}
 +2^{-1/2}\sqrt3\,\pi A_1\mathfrak M T^{1/4}\lambda^{-1/4}\dott
 \end{aligned}
\end{equation}}
\argument{
 \cref{set:rec:modules.eq:rec:heat-interface-state};
 \cref{set:rec:modules.eq:rec:heat-interface-mark};
 \cref{set:rec:modules.eq:rec:first-source-interface};
 \cref{set:rec:scheme.addressed-observation-laws};
 the assumption that for all $\varrho\in\Theta$, $s\in\hsbrackets{0,T}$, $y,e\in\R^d$ with $\chi=1$ it holds that
 $Y_1^\varrho\hsparen{s,y}=\mathbf{Y}\hsparen{s,y,\boldsymbol{\xi}^{\hsparen{\varrho,0}}}
 +s\boldsymbol{\mathsf F}\hsparen{\boldsymbol{\xi}^{\hsparen{\varrho,1}}}\mathbf{e}$
 and $Z_1^\varrho\hsparen{s,y,e}=\mathcal Z\hsparen{s,y,e,\boldsymbol{\xi}^{\hsparen{\varrho,0}}}$;
 the fact that $A_3\le A_1$;
 the fact that for all $t\in\hsopenclosed{0,T}$ it holds that
 $t\exp\hsparen{-\lambda t}\le\hsparen{\mathrm e\lambda}^{-1}$;
 Minkowski's inequality; H\"older's inequality;
}{that for all $\varrho\in\Theta$, $t\in\hsopenclosed{0,T}$, $x,e\in\R^d$ with $\chi=1$ it holds that
\begin{equation}\llabel{eq:discounted-first-lift}
 \exp\hsparen{-\lambda t}\LpNorm{Y_1^\varrho\hsparen{t,x}}_{L^{2-\theta/n}\hsparen{\Prob;\R^{d+1}}}
 \le A_0+A_1\hsparen{\mathrm e\lambda}^{-1}
\end{equation}
and
\begin{equation}\llabel{eq:discounted-first-direction}
 \exp\hsparen{-\lambda t}\LpNorm{Z_1^\varrho\hsparen{t,x,e}}_{L^{2-\theta/n}\hsparen{\Prob;\R^{d+1}}}
 \le2^{-1/2}A_0\hsabs{e}\dott
\end{equation}}
\argument{
 \cref{set:rec:scheme.addressed-observation-laws};
 \lref{eq:rec:weight-selection-mark};
 \lref{weighted-envelope}; \lref{eq:rec:weighted-Z}; \lref{eq:rec:weighted-D};
 \lref{eq:discounted-first-lift}; \lref{eq:discounted-first-direction};
 the assumption that for all $i\in\hsset{1,2,\ldots,n}$, $\eta\in\Theta$, $y,e\in\R^d$ it holds that
 $Y_i^\eta\hsparen{0,y}=\mathbf{Y}\hsparen{0,y,\boldsymbol{\xi}^{\hsparen{\eta,0}}}$
 and $Z_i^\eta\hsparen{0,y,e}=0$;
}{that for all $i\in\hsset{0,1,\ldots,n-1}$ with $\eta_i\le\mathfrak M$ it holds that
\begin{equation}\llabel{induction-step}
 \eta_{i+1}\le\mathfrak M\dott
\end{equation}}
\argument{\lref{induction-base}; \lref{induction-step};
 induction;
}{\lref{induction-claim}\dott}
\startnewargseq
\argument{\lref{weighted-envelope}; \lref{pointwise-linearity}; \lref{induction-claim};
}{\lref{moments}\dott}
\end{aproof}

\begin{athm}{proposition}{prop:rec:short-moments}
Assume \cref{set:rec:scheme}, let $\varrho\in\hsparen{-\infty,1}$ satisfy
$\varrho=\pi A_1\hsparen{T/2}^{1/2}$ and
\begin{equation}\llabel{eq:calibration}
 A_2=\frac{2A_0+\pi A_1T}{2\hsparen{1-\varrho}},
\end{equation}
and let $j\in\hsset{0,1,\ldots,n}$, $e\in\R^d$ \cfload.
Then
\begin{enumerate}[label=(\roman*)]
\item\llabel{measurable} it holds for all $\vartheta\in\Theta$ that $Y_j^\vartheta$ is measurable and
\item\llabel{moments} it holds for all $\vartheta\in\Theta$ that
\begin{equation}\llabel{eq:rec:short-moments}
\begin{gathered}
 \textstyle\sup_{t\in\hsbrackets{0,T},\,x\in\R^d}
 \LpNorm{Y_j^\vartheta\hsparen{t,x}}_{L^{2-\theta j/n}\hsparen{\Prob;\R^{d+1}}}
 \le\frac{2A_0+\pi A_1T}{2\hsparen{1-\varrho}}\\
 \textstyle\text{and}\qquad
 \sup_{t\in\hsbrackets{0,T},\,x\in\R^d}
 \LpNorm{Z_j^\vartheta\hsparen{t,x,e}}_{L^{2-\theta j/n}\hsparen{\Prob;\R^{d+1}}}
 \le\frac{\hsparen{2A_0+\pi A_1T}\hsabs{e}}{2\hsparen{1-\varrho}}.
\end{gathered}
\end{equation}
\end{enumerate}
\cfout
\end{athm}
\begin{aproof}
Throughout this proof let
\begin{equation}\llabel{regular-depth-set}
 \mathbf J=\hsset*{m\in\hsset{0,1,\ldots,n}\colon
 \hsbrackets*{\begin{aligned}
 &\forall\,\vartheta,\eta\in\Theta,\,E\in\mathcal B\hsparen{\R^{d+1}},\,
 t\in\hsbrackets{0,T},\,x,y\in\R^d\colon\\
 &\quad\hsparen{\hsparen{Y_m^\vartheta}^{-1}\hsparen{E}
 \in\mathcal B\hsparen{\hsbrackets{0,T}\times\R^d}\otimes\mathcal F^\vartheta}\\
 &\quad{}\land\hsparen{\hsparen{Z_m^\vartheta}^{-1}\hsparen{E}
 \in\mathcal B\hsparen{\hsbrackets{0,T}\times\R^{2d}}\otimes\mathcal F^\vartheta}\\
 &\quad{}\land\hsparen{\hsparen{Y_m^\vartheta\hsparen{t,x},Z_m^\vartheta\hsparen{t,x,y}}_*\hsparen{\Prob}
 =\hsparen{Y_m^\eta\hsparen{t,x},Z_m^\eta\hsparen{t,x,y}}_*\hsparen{\Prob}}
 \end{aligned}}}\ifnocf.
\end{equation}
\cfload[.]
\startnewargseq
\argument{
 \lref{eq:calibration};
 the assumption that $\varrho<1$;
 the assumption that $A_0,A_1\in\hsclosedopen{1,\infty}$;
 the assumption that $T\in\hsparen{0,\infty}$;
}{that $0\le A_0\le A_2$ and
\begin{equation}\llabel{calibration}
 A_0+\frac{\pi A_1T}{2}+\varrho A_2=A_2\dott
\end{equation}}
\argument{
 \cref{set:analytic:seeds.extensions};
 \cref{set:rec:scheme.relative-seeds};
 the assumption that $\xi_{k,b}^\vartheta$, $\hsparen{\vartheta,k,b}\in\Theta\times\N\times\hsset{0,1}$, are independent;
 the assumption that for all $\vartheta\in\Theta$, $k\in\N$ it holds that
 $\xi_{k,0}^\vartheta$ is a standard normal \RV\ and that
 $\xi_{k,1}^\vartheta$ is a uniformly distributed \RV\ on $\hsparen{0,1}$;
 the assumption that for all $\vartheta\in\Theta$ it holds that
 $\hsparen{V^\vartheta}_*\hsparen{\Prob}=\operatorname{Beta}\hsparen{1/2,1/2}$
 and that $\mathfrak G^\vartheta$ is a standard normal \RV;
 the assumption that for all $\vartheta\in\Theta$ it holds that
 $V^\vartheta$, $\mathfrak G^\vartheta$, and
 $\hsparen{\xi_{k,b}^\zeta}_{\hsparen{\zeta,k,b}\in\hsparen{\mathfrak T_\vartheta\backslash\hsset{\vartheta}}\times\N\times\hsset{0,1}}$
 are independent;
}{that for all $\vartheta\in\Theta$ it holds that
\begin{equation}\llabel{primitive-branch-law}
\begin{aligned}
 &\hsparen[\big]{V^\vartheta,\mathfrak G^\vartheta,
 \boldsymbol{\xi}^{\hsparen{\vartheta,0}},
 \boldsymbol{\xi}^{\hsparen{\vartheta,1}},
 \boldsymbol{\xi}^{\hsparen{\vartheta,2}}}_*\hsparen{\Prob}=\hsparen{V^{\hsparen{0}},\mathfrak G^{\hsparen{0}}}_*\hsparen{\Prob}
 \otimes\hsparen[\big]{\hsparen{\boldsymbol{\xi}^{\hsparen{0}}}_*\hsparen{\Prob}}^{\otimes3}\dott
\end{aligned}
\end{equation}}
\argument{
 \cref{set:rec:scheme.relative-seeds};
 \cref{set:rec:scheme.coefficient-evaluation};
 \cref{set:rec:scheme.eq:rec:Q};
 \cref{set:rec:scheme.eq:rec:Z};
 \cref{set:rec:scheme.eq:rec:D};
 \lref{regular-depth-set};
 the assumption that $\chi\in\hsset{0,1}$;
 the assumption that $\mathbf Y$, $\mathcal Z$, and $\boldsymbol{\mathsf F}$ are measurable;
 the assumption that for all $r\in\hsset{1,2,\ldots,n}$ it holds that $\boldsymbol{\mathsf K}_r$ is measurable;
 the assumption that for all $\vartheta\in\Theta$ it holds that
 $V^\vartheta$ and $\mathfrak G^\vartheta$ are $\mathcal F^\vartheta$-measurable;
 the assumption that for all $\vartheta\in\Theta$, $\omega\in\Omega$ it holds that
 $V^\vartheta\hsparen{\omega}\in\hsparen{0,1}$;
 the assumption that for all $r\in\hsset{1,2,\ldots,n}$, $\vartheta\in\Theta$, $x,y\in\R^d$ it holds that
 $Y_r^\vartheta\hsparen{0,x}=\mathbf Y\hsparen{0,x,\boldsymbol{\xi}^{\hsparen{\vartheta,0}}}$
 and $Z_r^\vartheta\hsparen{0,x,y}=0$;
 the assumption that for all $\vartheta\in\Theta$, $t\in\hsopenclosed{0,T}$, $x\in\R^d$ it holds that
 $X^\vartheta\hsparen{t,x}=x+\hsbrackets{2t\hsparen{1-V^\vartheta}}^{1/2}\mathfrak G^\vartheta$;
 the assumption that for all $\vartheta\in\Theta$, $t\in\hsbrackets{0,T}$, $x,y\in\R^d$ with $\chi=1$ it holds that
 $Y_1^\vartheta\hsparen{t,x}=\mathbf Y\hsparen{t,x,\boldsymbol{\xi}^{\hsparen{\vartheta,0}}}
 +t\boldsymbol{\mathsf F}\hsparen{\boldsymbol{\xi}^{\hsparen{\vartheta,1}}}\mathbf e$
 and $Z_1^\vartheta\hsparen{t,x,y}=\mathcal Z\hsparen{t,x,y,\boldsymbol{\xi}^{\hsparen{\vartheta,0}}}$;
 the fact that for all $\vartheta\in\Theta$, $\zeta\in\mathfrak T_\vartheta$ it holds that
 $\mathcal F^\zeta\subseteq\mathcal F^\vartheta$;
}{that for all $m\in\mathbf J\cap\hsset{0,1,\ldots,n-1}$, $\vartheta\in\Theta$,
 $E\in\mathcal B\hsparen{\R^{d+1}}$ it holds that
\begin{equation}\llabel{measurable-successors}
\begin{gathered}
 \hsparen{Y_{m+1}^\vartheta}^{-1}\hsparen{E}
 \in\mathcal B\hsparen{\hsbrackets{0,T}\times\R^d}\otimes\mathcal F^\vartheta
 \qquad\text{and}\qquad
 \hsparen{Z_{m+1}^\vartheta}^{-1}\hsparen{E}
 \in\mathcal B\hsparen{\hsbrackets{0,T}\times\R^{2d}}\otimes\mathcal F^\vartheta\dott
\end{gathered}
\end{equation}}
\argument{
 \lref{primitive-branch-law};
 the assumption that $\mathbf Y$ is measurable;
 the assumption that for all $m\in\hsset{1,2,\ldots,n}$, $\vartheta\in\Theta$, $x,y\in\R^d$ it holds that
 $Y_m^\vartheta\hsparen{0,x}=\mathbf Y\hsparen{0,x,\boldsymbol{\xi}^{\hsparen{\vartheta,0}}}$
 and $Z_m^\vartheta\hsparen{0,x,y}=0$;
}{that for all $m\in\hsset{1,2,\ldots,n}$, $\vartheta,\eta\in\Theta$, $x,y\in\R^d$ it holds that
\begin{equation}\llabel{zero-time-address-laws}
 \hsparen{Y_m^\vartheta\hsparen{0,x},Z_m^\vartheta\hsparen{0,x,y}}_*\hsparen{\Prob}
 =\hsparen{Y_m^\eta\hsparen{0,x},Z_m^\eta\hsparen{0,x,y}}_*\hsparen{\Prob}\dott
\end{equation}}
\argument{
 \lref{primitive-branch-law};
 the assumption that $\mathbf Y$, $\mathcal Z$, and $\boldsymbol{\mathsf F}$ are measurable;
 the assumption that for all $\vartheta\in\Theta$, $t\in\hsbrackets{0,T}$, $x,y\in\R^d$ with $\chi=1$ it holds that
 $Y_1^\vartheta\hsparen{t,x}=\mathbf Y\hsparen{t,x,\boldsymbol{\xi}^{\hsparen{\vartheta,0}}}
 +t\boldsymbol{\mathsf F}\hsparen{\boldsymbol{\xi}^{\hsparen{\vartheta,1}}}\mathbf e$
 and $Z_1^\vartheta\hsparen{t,x,y}=\mathcal Z\hsparen{t,x,y,\boldsymbol{\xi}^{\hsparen{\vartheta,0}}}$;
}{that for all $\vartheta,\eta\in\Theta$, $t\in\hsbrackets{0,T}$, $x,y\in\R^d$ with $\chi=1$ it holds that
\begin{equation}\llabel{first-step-address-laws}
 \hsparen{Y_1^\vartheta\hsparen{t,x},Z_1^\vartheta\hsparen{t,x,y}}_*\hsparen{\Prob}
 =\hsparen{Y_1^\eta\hsparen{t,x},Z_1^\eta\hsparen{t,x,y}}_*\hsparen{\Prob}\dott
\end{equation}}
\argument{
 \cref{set:analytic:seeds.extensions};
 \cref{set:rec:scheme.relative-seeds};
 \cref{set:rec:scheme.coefficient-evaluation};
 \cref{set:rec:scheme.eq:rec:Q};
 \lref{regular-depth-set}; \lref{primitive-branch-law};
 the assumption that $\mathbf Y$ and $\mathcal Z$ are measurable;
 the assumption that for all $\vartheta\in\Theta$ it holds that $\mathscr P^\vartheta$ and $\mathscr Q^\vartheta$ are independent;
 the assumption that for all $r\in\hsset{1,2,\ldots,n}$, $\vartheta\in\Theta$ it holds that
 $\hsbrackets{0,T}\times\R^d\times\hsparen{\R^{d+1}}^\N\times\Omega
 \ni\hsparen{s,z,a,\omega}\mapsto
 \boldsymbol{\mathsf K}_r\hsparen{s,z,a,\boldsymbol{\xi}^{\hsparen{\vartheta,1}}\hsparen{\omega}}
 \in\R^d\times\R^{d+1}$ is
 $\hsparen{\mathcal B\hsparen{\hsbrackets{0,T}\times\R^d}
 \otimes\mathcal B\hsparen{\R^{d+1}}^{\otimes\N}\otimes\mathscr P^\vartheta}$-measurable;
 the assumption that for all $\vartheta\in\Theta$, $t\in\hsopenclosed{0,T}$, $x\in\R^d$ it holds that
 $X^\vartheta\hsparen{t,x}=x+\hsbrackets{2t\hsparen{1-V^\vartheta}}^{1/2}\mathfrak G^\vartheta$;
 Fubini's theorem;
}{that for all $m\in\mathbf J\cap\hsset{0,1,\ldots,n-1}$, $\vartheta,\eta\in\Theta$,
 $t\in\hsopenclosed{0,T}$, $x,y\in\R^d$ it holds that
\begin{equation}\llabel{recursive-address-laws}
\begin{aligned}
 &\hsparen[\big]{V^\vartheta,\mathfrak G^\vartheta,
 \mathbf Y\hsparen{t,x,\boldsymbol{\xi}^{\hsparen{\vartheta,0}}},
 \mathcal Z\hsparen{t,x,y,\boldsymbol{\xi}^{\hsparen{\vartheta,0}}},
 \mathbf Q_m^\vartheta\hsparen{t,x}}_*\hsparen{\Prob}\\
 &=\hsparen[\big]{V^\eta,\mathfrak G^\eta,
 \mathbf Y\hsparen{t,x,\boldsymbol{\xi}^{\hsparen{\eta,0}}},
 \mathcal Z\hsparen{t,x,y,\boldsymbol{\xi}^{\hsparen{\eta,0}}},
 \mathbf Q_m^\eta\hsparen{t,x}}_*\hsparen{\Prob}\dott
\end{aligned}
\end{equation}}
\argument{
 \cref{set:rec:scheme.eq:rec:Z};
 \cref{set:rec:scheme.eq:rec:D};
 \lref{regular-depth-set}; \lref{measurable-successors};
 \lref{zero-time-address-laws}; \lref{first-step-address-laws}; \lref{recursive-address-laws};
 the assumption that $\chi\in\hsset{0,1}$;
}{that
\begin{equation}\llabel{regular-depths}
 \hsset{m+1\colon m\in\mathbf J\cap\hsset{0,1,\ldots,n-1}}\subseteq\mathbf J\dott
\end{equation}}
\argument{
 \lref{regular-depth-set};
 the assumption that for all $\vartheta\in\Theta$ it holds that $Y_0^\vartheta=0$ and $Z_0^\vartheta=0$;
}{that \llabel{regular-depth-base}$0\in\mathbf J$\dott}
\argument{
 \lref{regular-depth-set}; \lref{regular-depths}; \lref{regular-depth-base}; induction;
}{that
\begin{equation}\llabel{all-depths}
 \mathbf J=\hsset{0,1,\ldots,n}\dott
\end{equation}}
\argument{
 \lref{regular-depth-set};
 \lref{all-depths};
 the fact that for all $\vartheta\in\Theta$ it holds that $\mathcal F^\vartheta\subseteq\mathcal S$;
}{\cref{prop:rec:short-moments.measurable}\dott}
\startnewargseq
\argument{
 \cref{set:rec:scheme.eq:rec:D};
 the assumption that $\chi\in\hsset{0,1}$;
 the assumption that for all $\vartheta\in\Theta$ it holds that $Z_0^\vartheta=0$;
 the assumption that for all $m\in\hsset{1,2,\ldots,n}$, $\vartheta\in\Theta$, $x,y\in\R^d$ it holds that
 $Z_m^\vartheta\hsparen{0,x,y}=0$;
 the assumption that for all $\vartheta\in\Theta$, $t\in\hsbrackets{0,T}$, $x\in\R^d$, $\omega\in\Omega\backslash N$ it holds that
 $\R^d\ni y\mapsto\mathcal Z\hsparen{t,x,y,\boldsymbol{\xi}^\vartheta\hsparen{\omega}}\in\R^{d+1}$ is linear;
 the assumption that for all $\vartheta\in\Theta$, $t\in\hsbrackets{0,T}$, $x,y\in\R^d$ with $\chi=1$ it holds that
 $Z_1^\vartheta\hsparen{t,x,y}=\mathcal Z\hsparen{t,x,y,\boldsymbol{\xi}^{\hsparen{\vartheta,0}}}$;
}{that for all $m\in\hsset{0,1,\ldots,n}$, $\vartheta\in\Theta$, $t\in\hsbrackets{0,T}$,
 $x,y,z\in\R^d$, $\alpha,\beta\in\R$, $\omega\in\Omega\backslash N$ it holds that
\begin{equation}\llabel{pointwise-linearity}
 Z_m^\vartheta\hsparen{t,x,\alpha y+\beta z,\omega}
 =\alpha Z_m^\vartheta\hsparen{t,x,y,\omega}
 +\beta Z_m^\vartheta\hsparen{t,x,z,\omega}\dott
\end{equation}}
\argument{
 \cref{set:rec:modules.eq:rec:heat-interface-state};
 \cref{set:rec:scheme.addressed-observation-laws};
 the assumption that for all $m\in\hsset{1,2,\ldots,n}$, $\vartheta\in\Theta$, $x,y\in\R^d$ it holds that
 $Y_m^\vartheta\hsparen{0,x}=\mathbf Y\hsparen{0,x,\boldsymbol{\xi}^{\hsparen{\vartheta,0}}}$
 and $Z_m^\vartheta\hsparen{0,x,y}=0$;
 H\"older's inequality;
}{that for all $m\in\hsset{1,2,\ldots,n}$, $\vartheta\in\Theta$, $x\in\R^d$,
 $y\in\R^d\backslash\hsset{0}$ it holds that
\begin{equation}\llabel{initial-moments}
 \max\hsset{
 \LpNorm{Y_m^\vartheta\hsparen{0,x}}_{L^{2-\theta m/n}\hsparen{\Prob;\R^{d+1}}},
 \hsabs{y}^{-1}\LpNorm{Z_m^\vartheta\hsparen{0,x,y}}_{L^{2-\theta m/n}\hsparen{\Prob;\R^{d+1}}}}
 \le A_0\dott
\end{equation}}
\argument{
 \cref{set:rec:modules.eq:rec:heat-interface-state};
 \cref{set:rec:modules.eq:rec:heat-interface-mark};
 \cref{set:rec:modules.eq:rec:first-source-interface};
 \cref{set:rec:scheme.addressed-observation-laws};
 the assumption that for all $\vartheta\in\Theta$, $t\in\hsbrackets{0,T}$, $x,y\in\R^d$ with $\chi=1$ it holds that
 $Y_1^\vartheta\hsparen{t,x}=\mathbf Y\hsparen{t,x,\boldsymbol{\xi}^{\hsparen{\vartheta,0}}}
 +t\boldsymbol{\mathsf F}\hsparen{\boldsymbol{\xi}^{\hsparen{\vartheta,1}}}\mathbf e$
 and $Z_1^\vartheta\hsparen{t,x,y}=\mathcal Z\hsparen{t,x,y,\boldsymbol{\xi}^{\hsparen{\vartheta,0}}}$;
 the fact that $A_3\le A_1$;
 Minkowski's inequality; H\"older's inequality;
}{that for all $\vartheta\in\Theta$, $t\in\hsopenclosed{0,T}$, $x\in\R^d$,
 $y\in\R^d\backslash\hsset{0}$ with $\chi=1$ it holds that
\begin{equation}\llabel{direct-moments}
 \max\hsset{
 \LpNorm{Y_1^\vartheta\hsparen{t,x}}_{L^{2-\theta/n}\hsparen{\Prob;\R^{d+1}}},
 \hsabs{y}^{-1}\LpNorm{Z_1^\vartheta\hsparen{t,x,y}}_{L^{2-\theta/n}\hsparen{\Prob;\R^{d+1}}}}
 \le A_0+tA_3\le A_0+\frac{\pi A_1T}{2}\dott
\end{equation}}
In the following for every $m\in\hsset{0,1,\ldots,n}$ let
\begin{equation}\llabel{envelope}
\begin{aligned}
 \eta_m=\max\hsset[\Bigg]{&\sup_{t\in\hsbrackets{0,T},\,x\in\R^d,\,\vartheta\in\Theta}
 \LpNorm{Y_m^\vartheta\hsparen{t,x}}_{L^{2-\theta m/n}\hsparen{\Prob;\R^{d+1}}},\\
 &\sup_{t\in\hsbrackets{0,T},\,x\in\R^d,\,y\in\R^d\backslash\hsset{0},\,\vartheta\in\Theta}
 \hsabs{y}^{-1}\LpNorm{Z_m^\vartheta\hsparen{t,x,y}}_{L^{2-\theta m/n}\hsparen{\Prob;\R^{d+1}}}}\ifnocf.
\end{aligned}
\end{equation}
\cfload[.]
\startnewargseq
We claim that for all $m\in\hsset{0,1,\ldots,n}$ it holds that
\begin{equation}\llabel{induction-claim}
 \eta_m\le A_2.
\end{equation}
We prove \lref{induction-claim} by induction on $m\in\hsset{0,1,\ldots,n}$.
For the base case $m=0$:
\startnewargseq
\argument{
 \lref{calibration}; \lref{envelope};
 the assumption that for all $\vartheta\in\Theta$ it holds that $Y_0^\vartheta=0$ and $Z_0^\vartheta=0$;
}{that
\begin{equation}\llabel{induction-base}
 \eta_0=0\le A_2\dott
\end{equation}}
This proves \lref{induction-claim} in the base case $m=0$.
For the induction step we assume that there exists $k\in\hsset{0,1,\ldots,n-1}$ which satisfies that
\begin{equation}\llabel{induction-hypothesis}
 \eta_k\le A_2\ifnocf.
\end{equation}
\cfload[.]
\startnewargseq
\argument{
 \lref{regular-depth-set}; \lref{all-depths}; \lref{envelope}; \lref{induction-hypothesis};
}{that for all $\vartheta\in\Theta$, $s\in\hsbrackets{0,T}$, $z\in\R^d$ it holds that
\begin{equation}\llabel{coefficient-input-moment}
 \LpNorm{Y_k^{\hsparen{\vartheta,1,0,1}}\hsparen{s,z}}_{L^{2-\theta k/n}\hsparen{\Prob;\R^{d+1}}}
 \le\eta_k\le A_2\dott
\end{equation}}
\argument{
 \cref{set:rec:modules.eq:rec:sampler-interface};
 \cref{set:rec:scheme.coefficient-seed-realization};
 \lref{regular-depth-set}; \lref{all-depths}; \lref{coefficient-input-moment};
 the fact that for all $\vartheta\in\Theta$, $s\in\hsbrackets{0,T}$, $z\in\R^d$ it holds that
 $Y_k^{\hsparen{\vartheta,1,0,1}}\hsparen{s,z},Y_k^{\hsparen{\vartheta,1,0,2}}\hsparen{s,z},\ldots$ are \iid;
 the fact that for all $\vartheta\in\Theta$, $s\in\hsbrackets{0,T}$, $z\in\R^d$ it holds that
 $\sigma\hsparen{Y_k^{\hsparen{\vartheta,1,0,i}}\hsparen{s,z}\colon i\in\N}$ and $\mathscr P^\vartheta$ are independent;
}{that for all $\vartheta\in\Theta$, $s\in\hsbrackets{0,T}$, $z\in\R^d$ it holds that
\begin{equation}\llabel{deterministic-coefficient-moment}
\begin{aligned}
 &\E\hsbrackets[\Big]{\hsabs{\boldsymbol{\mathsf K}_{k+1}\hsparen[\big]{s,z,
  \hsparen[\big]{Y_k^{\hsparen{\vartheta,1,0,i}}\hsparen{s,z}}_{i\in\N},
  \boldsymbol{\xi}^{\hsparen{\vartheta,1}}}}^{2-\theta\hsparen{k+1}/n}}\\
 &=\E\hsbrackets[\Big]{\hsabs{\mathsf S_{k+1}^{s,z}\hsparen{
  Y_k^{\hsparen{\vartheta,1,0,1}}\hsparen{s,z}}}^{2-\theta\hsparen{k+1}/n}}
 \le\hsparen{A_1}^{2-\theta\hsparen{k+1}/n}\dott
\end{aligned}
\end{equation}}
\argument{
 \cref{set:rec:scheme.relative-seeds};
 \cref{set:rec:scheme.coefficient-evaluation};
 \lref{regular-depth-set}; \lref{all-depths}; \lref{deterministic-coefficient-moment};
 the assumption that for all $\vartheta\in\Theta$ it holds that
 $\hsbrackets{0,T}\times\R^d\times\hsparen{\R^{d+1}}^\N\times\Omega
 \ni\hsparen{s,z,a,\omega}\mapsto
 \boldsymbol{\mathsf K}_{k+1}\hsparen{s,z,a,\boldsymbol{\xi}^{\hsparen{\vartheta,1}}\hsparen{\omega}}
 \in\R^d\times\R^{d+1}$ is
 $\hsparen{\mathcal B\hsparen{\hsbrackets{0,T}\times\R^d}
 \otimes\mathcal B\hsparen{\R^{d+1}}^{\otimes\N}\otimes\mathscr P^\vartheta}$-measurable;
 the assumption that for all $\vartheta\in\Theta$ it holds that $\mathscr P^\vartheta\subseteq\mathcal F^{\hsparen{\vartheta,1}}$;
 the fact that for all $\vartheta\in\Theta$, $i\in\N$ it holds that
 $\mathcal F^{\hsparen{\vartheta,1,0,i}}\subseteq\mathcal F^{\hsparen{\vartheta,1}}$;
 the fact that for all $\vartheta\in\Theta$, $t\in\hsopenclosed{0,T}$, $x\in\R^d$ it holds that
 $\mathcal F^{\hsparen{\vartheta,1}}$ and $\sigma\hsparen{tV^\vartheta,X^\vartheta\hsparen{t,x}}$ are independent;
 Fubini's theorem;
}{that for all $\vartheta\in\Theta$, $t\in\hsopenclosed{0,T}$, $x\in\R^d$,
 $E\in\mathcal B\hsparen{\hsbrackets{0,T}\times\R^d}$ it holds that
\begin{equation}\llabel{integrated-coefficient-moment}
\begin{aligned}
 &\E\hsbrackets[\Big]{\mathbf1_E\hsparen{tV^\vartheta,X^\vartheta\hsparen{t,x}}
  \hsabs{\hsparen{\mathfrak B_k^\vartheta\hsparen{t,x},\mathfrak R_k^\vartheta\hsparen{t,x}}}^{2-\theta\hsparen{k+1}/n}}\\
 &=\int_E\E\hsbrackets[\Big]{\hsabs{\boldsymbol{\mathsf K}_{k+1}\hsparen[\big]{s,z,
  \hsparen[\big]{Y_k^{\hsparen{\vartheta,1,0,i}}\hsparen{s,z}}_{i\in\N},
  \boldsymbol{\xi}^{\hsparen{\vartheta,1}}}}^{2-\theta\hsparen{k+1}/n}}\,
  \hsparen{tV^\vartheta,X^\vartheta\hsparen{t,x}}_*\hsparen{\Prob}\hsparen{\dd s,\dd z}\\
 &\le\hsparen{A_1}^{2-\theta\hsparen{k+1}/n}
  \Prob\hsparen{\hsparen{tV^\vartheta,X^\vartheta\hsparen{t,x}}^{-1}\hsparen{E}}\dott
\end{aligned}
\end{equation}}
\argument{
 \lref{integrated-coefficient-moment};
}{that for all $\vartheta\in\Theta$, $t\in\hsopenclosed{0,T}$, $x\in\R^d$ it holds that
\begin{equation}\llabel{coefficient-moments}
 \E\hsbrackets{\hsabs{\hsparen{\mathfrak B_k^\vartheta\hsparen{t,x},\mathfrak R_k^\vartheta\hsparen{t,x}}}^{2-\theta\hsparen{k+1}/n}
 \mid tV^\vartheta,X^\vartheta\hsparen{t,x}}
 \le\hsparen{A_1}^{2-\theta\hsparen{k+1}/n}\dott
\end{equation}}
\argument{
 \lref{regular-depth-set}; \lref{all-depths}; \lref{pointwise-linearity};
 \lref{envelope}; \lref{induction-hypothesis};
 the fact that $1<2-\theta\hsparen{k+1}/n\le2-\theta k/n$;
 the assumption that $\Prob\hsparen{N}=0$;
 H\"older's inequality;
}{that for all $\vartheta\in\Theta$, $s\in\hsbrackets{0,T}$, $z,y\in\R^d$ it holds that
\begin{equation}\llabel{deterministic-directional-moment}
\begin{aligned}
 \LpNorm{Z_k^{\hsparen{\vartheta,2}}\hsparen{s,z,y}}_{L^{2-\theta\hsparen{k+1}/n}\hsparen{\Prob;\R^{d+1}}}
 \le\LpNorm{Z_k^{\hsparen{\vartheta,2}}\hsparen{s,z,y}}_{L^{2-\theta k/n}\hsparen{\Prob;\R^{d+1}}}\le\eta_k\hsabs{y}\le A_2\hsabs{y}\dott
\end{aligned}
\end{equation}}
\argument{
 \lref{regular-depth-set}; \lref{all-depths}; \lref{deterministic-directional-moment};
 the assumption that for all $\vartheta\in\Theta$, $t\in\hsopenclosed{0,T}$, $x\in\R^d$ it holds that
 $X^\vartheta\hsparen{t,x}=x+\hsbrackets{2t\hsparen{1-V^\vartheta}}^{1/2}\mathfrak G^\vartheta$;
 the fact that for all $\vartheta\in\Theta$ it holds that
 $\mathcal F^{\hsparen{\vartheta,2}}$ and
 $\sigma\hsparen{V^\vartheta,\mathfrak G^\vartheta,\mathcal F^{\hsparen{\vartheta,1}}}$ are independent;
 the assumption that for all $\vartheta\in\Theta$, $t\in\hsopenclosed{0,T}$, $x\in\R^d$ it holds that
 $\hsparen{\mathfrak B_k^\vartheta\hsparen{t,x},\mathfrak R_k^\vartheta\hsparen{t,x}}$ is
 $\sigma\hsparen{V^\vartheta,\mathfrak G^\vartheta,\mathcal F^{\hsparen{\vartheta,1}}}$-measurable;
 Fubini's theorem;
}{that for all $\vartheta\in\Theta$, $t\in\hsopenclosed{0,T}$, $x\in\R^d$ it holds that
\begin{equation}\llabel{conditional-directional-moment}
\begin{aligned}
 &\E\hsbrackets[\Big]{\hsabs{Z_k^{\hsparen{\vartheta,2}}\hsparen{
  tV^\vartheta,X^\vartheta\hsparen{t,x},\mathfrak B_k^\vartheta\hsparen{t,x}}}^{2-\theta\hsparen{k+1}/n}
  \mid\sigma\hsparen{V^\vartheta,\mathfrak G^\vartheta,\mathcal F^{\hsparen{\vartheta,1}}}}\\
 &\le\hsparen{A_2}^{2-\theta\hsparen{k+1}/n}
  \hsabs{\mathfrak B_k^\vartheta\hsparen{t,x}}^{2-\theta\hsparen{k+1}/n}\dott
\end{aligned}
\end{equation}}
\argument{
 \cref{set:rec:scheme.eq:rec:Q};
 \lref{coefficient-moments}; \lref{conditional-directional-moment};
 the fact that $1<2-\theta\hsparen{k+1}/n$;
 the assumption that for all $\vartheta\in\Theta$, $t\in\hsopenclosed{0,T}$, $x\in\R^d$ it holds that
 $X^\vartheta\hsparen{t,x}=x+\hsbrackets{2t\hsparen{1-V^\vartheta}}^{1/2}\mathfrak G^\vartheta$;
 the fact that for all $\vartheta\in\Theta$, $t\in\hsopenclosed{0,T}$, $x\in\R^d$ it holds that
 $\sigma\hsparen{tV^\vartheta,\mathfrak G^\vartheta}=\sigma\hsparen{tV^\vartheta,X^\vartheta\hsparen{t,x}}$;
 the fact that $\operatornorm{\mathsf Q}_{\mathrm{op}}\le1$;
 the tower property of conditional expectation; conditional Minkowski's inequality;
}{that for all $\vartheta\in\Theta$, $t\in\hsopenclosed{0,T}$, $x\in\R^d$ it holds that
\begin{equation}\llabel{conditional-Q-estimate}
\begin{aligned}
 &\hsparen[\big]{\E\hsbrackets{\hsabs{\mathbf Q_k^\vartheta\hsparen{t,x}}^{2-\theta\hsparen{k+1}/n}
  \mid tV^\vartheta,\mathfrak G^\vartheta}}^{n/\hsparen{2n-\theta\hsparen{k+1}}}\\
 &\le\hsparen{tV^\vartheta}^{1/2}
  \hsparen[\big]{\E\hsbrackets{\hsabs{\mathfrak R_k^\vartheta\hsparen{t,x}}^{2-\theta\hsparen{k+1}/n}
  \mid tV^\vartheta,\mathfrak G^\vartheta}}^{n/\hsparen{2n-\theta\hsparen{k+1}}}\\
 &\quad+\hsparen[\Big]{\E\hsbrackets[\Big]{\hsabs{Z_k^{\hsparen{\vartheta,2}}\hsparen{
  tV^\vartheta,X^\vartheta\hsparen{t,x},\mathfrak B_k^\vartheta\hsparen{t,x}}}^{2-\theta\hsparen{k+1}/n}
  \mid tV^\vartheta,\mathfrak G^\vartheta}}^{n/\hsparen{2n-\theta\hsparen{k+1}}}\\
 &\le A_1\hsparen{tV^\vartheta}^{1/2}
  +A_2\hsparen[\big]{\E\hsbrackets{\hsabs{\mathfrak B_k^\vartheta\hsparen{t,x}}^{2-\theta\hsparen{k+1}/n}
  \mid tV^\vartheta,\mathfrak G^\vartheta}}^{n/\hsparen{2n-\theta\hsparen{k+1}}}\\
 &\le A_1\hsparen{\hsparen{tV^\vartheta}^{1/2}+A_2}\dott
\end{aligned}
\end{equation}}
\argument{
 \lref{conditional-Q-estimate};
}{that for all $\vartheta\in\Theta$, $t\in\hsopenclosed{0,T}$, $x\in\R^d$ it holds that
\begin{equation}\llabel{conditional-Q}
 \E\hsbrackets{\hsabs{\mathbf Q_k^\vartheta\hsparen{t,x}}^{2-\theta\hsparen{k+1}/n}
 \mid tV^\vartheta,\mathfrak G^\vartheta}
 \le\hsparen{A_1}^{2-\theta\hsparen{k+1}/n}
 \hsparen{\hsparen{tV^\vartheta}^{1/2}+A_2}^{2-\theta\hsparen{k+1}/n}\dott
\end{equation}}
\argument{
 \cref{set:rec:modules.eq:rec:heat-interface-state};
 \cref{set:rec:modules.eq:rec:heat-interface-mark};
 \cref{set:rec:scheme.addressed-observation-laws};
 \cref{set:rec:scheme.eq:rec:Z};
 \cref{set:rec:scheme.eq:rec:D};
 \lref{eq:calibration}; \lref{conditional-Q};
 the assumption that for all $\vartheta\in\Theta$ it holds that
 $\hsparen{V^\vartheta}_*\hsparen{\Prob}=\operatorname{Beta}\hsparen{1/2,1/2}$;
 the assumption that for all $\vartheta\in\Theta$ it holds that $V^\vartheta$ and $\mathfrak G^\vartheta$ are independent;
 the fact that for all $\vartheta\in\Theta$ it holds that
 $\E\hsbrackets[\big]{V^\vartheta}=\E\hsbrackets[\big]{1-V^\vartheta}=1/2$;
 the fact that for all $\vartheta\in\Theta$, $y\in\R^d$ it holds that
 $\E\hsbrackets[\big]{\hsabs{\hsinner{y,\mathfrak G^\vartheta}}^2}=\hsabs{y}^2$;
 the fact that for all $t\in\hsbrackets{0,T}$, $s\in\hsbrackets{0,t}$ it holds that
 $\sqrt{s\hsparen{t-s}}\le t/2$;
 the fact that $1<2-\theta\hsparen{k+1}/n\le2$;
 Minkowski's inequality; H\"older's inequality;
}{that for all $\vartheta\in\Theta$, $t\in\hsopenclosed{0,T}$, $x\in\R^d$,
 $y\in\R^d\backslash\hsset{0}$ with $\hsparen{\chi=0}\lor\hsparen{k+1>1}$ it holds that
\begin{equation}\llabel{eq:short-pair}
\begin{aligned}
 &\max\hsset{
 \LpNorm{Y_{k+1}^\vartheta\hsparen{t,x}}_{L^{2-\theta\hsparen{k+1}/n}\hsparen{\Prob;\R^{d+1}}},
 \hsabs{y}^{-1}\LpNorm{Z_{k+1}^\vartheta\hsparen{t,x,y}}_{L^{2-\theta\hsparen{k+1}/n}\hsparen{\Prob;\R^{d+1}}}}\\
 &\le A_0+\frac{\pi A_1t}{2}+\pi A_1A_2\hsparen{\frac{t}{2}}^{1/2}
 \le A_0+\frac{\pi A_1T}{2}+\varrho A_2\dott
\end{aligned}
\end{equation}}
\argument{
 \lref{calibration}; \lref{initial-moments}; \lref{direct-moments}; \lref{envelope};
 \lref{eq:short-pair};
 the assumption that $\chi\in\hsset{0,1}$;
}{that for all $i\in\hsset{0,1,\ldots,n-1}$ with $\eta_i\le A_2$ it holds that
\begin{equation}\llabel{induction-step}
 \eta_{i+1}\le A_2\dott
\end{equation}}
\argument{
 \lref{induction-base}; \lref{induction-step}; induction;
}{\lref{induction-claim}\dott}
\startnewargseq
\argument{
 \lref{eq:calibration};
 \lref{pointwise-linearity}; \lref{envelope}; \lref{induction-claim};
 the assumption that $\Prob\hsparen{N}=0$;
}{\lref{eq:rec:short-moments}\dott}
\end{aproof}

\subsection{Exact means and convergence}

\begin{athm}{theorem}{thm:rec:compatibility}
Assume \cref{set:rec:scheme}, assume for all $m\in\hsset{0,1,\ldots,n}$,
$\eta\in\Theta$, $t\in\hsbrackets{0,T}$, $x,y\in\R^d$ that
$\LpNorm{Y_m^\eta\hsparen{t,x}}_{L^{2-\theta m/n}\hsparen{\Prob;\R^{d+1}}}\le A_2$ and
\begin{equation}\llabel{moment-assumptions}
 \LpNorm{Z_m^\eta\hsparen{t,x,y}}_{L^{2-\theta m/n}\hsparen{\Prob;\R^{d+1}}}
 \le A_2\hsabs{y},
\end{equation}
and let $j\in\hsset{0,1,\ldots,n}$, $\vartheta\in\Theta$ \cfload.
Then it holds for all $t\in\hsbrackets{0,T}$, $x,y\in\R^d$ that
\begin{equation}\llabel{eq:rec:exact-means}
 \E\hsbrackets{Y_j^\vartheta\hsparen{t,x}}=z_j\hsparen{t,x}
 \qquad\text{and}\qquad
 \E\hsbrackets{Z_j^\vartheta\hsparen{t,x,y}}
 =\sqrt t\,\hsparen{\mathbb{D}_y\hsbrackets{z_j\hsparen{t,\cdot}}}\hsparen{x}\ifnocf.
\end{equation}
\cfout[.]
\end{athm}
\begin{aproof}
Throughout this proof let $\phi\colon\hsbrackets{0,T}\times\R^d\times\R^{d+1}\to\R^d$ and
$\psi\colon\hsbrackets{0,T}\times\R^d\times\R^{d+1}\to\R^{d+1}$ satisfy for all
$t\in\hsbrackets{0,T}$, $x\in\R^d$, $w=\hsparen{y,p}\in\R\times\R^d$ that
$\phi\hsparen{t,x,w}=\hsparen{\grad[p]{\Phi}}\hsparen{t,x,w}$ and
\begin{equation}\llabel{coefficient-functions}
 \psi\hsparen{t,x,w}=\hsparen[\big]{
 \Phi\hsparen{t,x,w}-\hsparen{1-\iota}\hsinner{\phi\hsparen{t,x,w},p},
 \hsparen{\grad[x]{\Phi}}\hsparen{t,x,w}+\hsparen{\partial_y\Phi}\hsparen{t,x,w}p},
\end{equation}
for every $m\in\hsset{0,1,\ldots,n-1}$, $s\in\hsbrackets{0,T}$ let
$h_{m,s}=\hsparen{h_{m,s}\hsparen{y}}_{y\in\R^d}\colon\R^d\to\R$ satisfy for all $y\in\R^d$ that
\begin{equation}\llabel{scalar-source}
 h_{m,s}\hsparen{y}=\Phi\hsparen{s,y,z_m\hsparen{s,y}},
\end{equation}
for every $m\in\hsset{0,1,\ldots,n-1}$ let
$f_m=\hsparen{f_m\hsparen{s,y}}_{\hsparen{s,y}\in\hsbrackets{0,T}\times\R^d}
\colon\hsbrackets{0,T}\times\R^d\to\R^{d+1}$ satisfy for all
$s\in\hsbrackets{0,T}$, $y\in\R^d$ that
\begin{equation}\llabel{eq:rec:parameter-source}
 f_m\hsparen{s,y}=\hsparen{h_{m,s}\hsparen{y},\hsparen{\grad{h_{m,s}}}\hsparen{y}},
\end{equation}
and let
\begin{equation}\llabel{regular-depth-set}
 \mathbf J=\hsset*{m\in\hsset{0,1,\ldots,n}\colon
 \hsbrackets*{\begin{aligned}
 &\forall\,\varrho,\eta\in\Theta,\,E\in\mathcal B\hsparen{\R^{d+1}},\,
 t\in\hsbrackets{0,T},\,x,y\in\R^d\colon\\
 &\quad\hsparen{\hsparen{Y_m^\varrho}^{-1}\hsparen{E}
 \in\mathcal B\hsparen{\hsbrackets{0,T}\times\R^d}\otimes\mathcal F^\varrho}\\
 &\quad{}\land\hsparen{\hsparen{Z_m^\varrho}^{-1}\hsparen{E}
 \in\mathcal B\hsparen{\hsbrackets{0,T}\times\R^{2d}}\otimes\mathcal F^\varrho}\\
 &\quad{}\land\hsparen{\hsparen{Y_m^\varrho\hsparen{t,x},Z_m^\varrho\hsparen{t,x,y}}_*\hsparen{\Prob}
 =\hsparen{Y_m^\eta\hsparen{t,x},Z_m^\eta\hsparen{t,x,y}}_*\hsparen{\Prob}}
 \end{aligned}}}\ifnocf.
\end{equation}
\cfload[.]
\startnewargseq
\argument{
 \cref{set:analytic:seeds.extensions};
 \cref{set:rec:scheme.relative-seeds};
 the assumption that $\xi_{k,b}^\varrho$, $\hsparen{\varrho,k,b}\in\Theta\times\N\times\hsset{0,1}$, are independent;
 the assumption that for all $\varrho\in\Theta$, $k\in\N$ it holds that
 $\xi_{k,0}^\varrho$ is a standard normal \RV\ and that
 $\xi_{k,1}^\varrho$ is a uniformly distributed \RV\ on $\hsparen{0,1}$;
 the assumption that for all $\varrho\in\Theta$ it holds that
 $\hsparen{V^\varrho}_*\hsparen{\Prob}=\operatorname{Beta}\hsparen{1/2,1/2}$
 and that $\mathfrak G^\varrho$ is a standard normal \RV;
 the assumption that for all $\varrho\in\Theta$ it holds that
 $V^\varrho$, $\mathfrak G^\varrho$, and
 $\hsparen{\xi_{k,b}^\zeta}_{\hsparen{\zeta,k,b}\in\hsparen{\mathfrak T_\varrho\backslash\hsset{\varrho}}\times\N\times\hsset{0,1}}$
 are independent;
}{that for all $\varrho\in\Theta$ it holds that
\begin{equation}\llabel{primitive-branch-law}
\begin{aligned}
 &\hsparen[\big]{V^\varrho,\mathfrak G^\varrho,
 \boldsymbol{\xi}^{\hsparen{\varrho,0}},
 \boldsymbol{\xi}^{\hsparen{\varrho,1}},
 \boldsymbol{\xi}^{\hsparen{\varrho,2}}}_*\hsparen{\Prob}=\hsparen{V^{\hsparen{0}},\mathfrak G^{\hsparen{0}}}_*\hsparen{\Prob}
 \otimes\hsparen[\big]{\hsparen{\boldsymbol{\xi}^{\hsparen{0}}}_*\hsparen{\Prob}}^{\otimes3}\dott
\end{aligned}
\end{equation}}
\argument{
 \cref{set:rec:scheme.relative-seeds};
 \cref{set:rec:scheme.coefficient-evaluation};
 \cref{set:rec:scheme.eq:rec:Q};
 \cref{set:rec:scheme.eq:rec:Z};
 \cref{set:rec:scheme.eq:rec:D};
 \lref{regular-depth-set};
 the assumption that $\chi\in\hsset{0,1}$;
 the assumption that $\mathbf Y$, $\mathcal Z$, and $\boldsymbol{\mathsf F}$ are measurable;
 the assumption that for all $r\in\hsset{1,2,\ldots,n}$ it holds that $\boldsymbol{\mathsf K}_r$ is measurable;
 the assumption that for all $\varrho\in\Theta$ it holds that
 $V^\varrho$ and $\mathfrak G^\varrho$ are $\mathcal F^\varrho$-measurable;
 the assumption that for all $\varrho\in\Theta$, $\omega\in\Omega$ it holds that
 $V^\varrho\hsparen{\omega}\in\hsparen{0,1}$;
 the assumption that for all $r\in\hsset{1,2,\ldots,n}$, $\varrho\in\Theta$, $x,y\in\R^d$ it holds that
 $Y_r^\varrho\hsparen{0,x}=\mathbf Y\hsparen{0,x,\boldsymbol{\xi}^{\hsparen{\varrho,0}}}$
 and $Z_r^\varrho\hsparen{0,x,y}=0$;
 the assumption that for all $\varrho\in\Theta$, $t\in\hsopenclosed{0,T}$, $x\in\R^d$ it holds that
 $X^\varrho\hsparen{t,x}=x+\hsbrackets{2t\hsparen{1-V^\varrho}}^{1/2}\mathfrak G^\varrho$;
 the assumption that for all $\varrho\in\Theta$, $t\in\hsbrackets{0,T}$, $x,y\in\R^d$ with $\chi=1$ it holds that
 $Y_1^\varrho\hsparen{t,x}=\mathbf Y\hsparen{t,x,\boldsymbol{\xi}^{\hsparen{\varrho,0}}}
 +t\boldsymbol{\mathsf F}\hsparen{\boldsymbol{\xi}^{\hsparen{\varrho,1}}}\mathbf e$
 and $Z_1^\varrho\hsparen{t,x,y}=\mathcal Z\hsparen{t,x,y,\boldsymbol{\xi}^{\hsparen{\varrho,0}}}$;
 the fact that for all $\varrho\in\Theta$, $\zeta\in\mathfrak T_\varrho$ it holds that
 $\mathcal F^\zeta\subseteq\mathcal F^\varrho$;
}{that for all $m\in\mathbf J\cap\hsset{0,1,\ldots,n-1}$, $\varrho\in\Theta$,
 $E\in\mathcal B\hsparen{\R^{d+1}}$ it holds that
\begin{equation}\llabel{measurable-successors}
\begin{gathered}
 \hsparen{Y_{m+1}^\varrho}^{-1}\hsparen{E}
 \in\mathcal B\hsparen{\hsbrackets{0,T}\times\R^d}\otimes\mathcal F^\varrho
 \qquad\text{and}\qquad
 \hsparen{Z_{m+1}^\varrho}^{-1}\hsparen{E}
 \in\mathcal B\hsparen{\hsbrackets{0,T}\times\R^{2d}}\otimes\mathcal F^\varrho\dott
\end{gathered}
\end{equation}}
\argument{
 \lref{primitive-branch-law};
 the assumption that $\mathbf Y$ is measurable;
 the assumption that for all $m\in\hsset{1,2,\ldots,n}$, $\varrho\in\Theta$, $x,y\in\R^d$ it holds that
 $Y_m^\varrho\hsparen{0,x}=\mathbf Y\hsparen{0,x,\boldsymbol{\xi}^{\hsparen{\varrho,0}}}$
 and $Z_m^\varrho\hsparen{0,x,y}=0$;
}{that for all $m\in\hsset{1,2,\ldots,n}$, $\varrho,\eta\in\Theta$, $x,y\in\R^d$ it holds that
\begin{equation}\llabel{zero-time-address-laws}
 \hsparen{Y_m^\varrho\hsparen{0,x},Z_m^\varrho\hsparen{0,x,y}}_*\hsparen{\Prob}
 =\hsparen{Y_m^\eta\hsparen{0,x},Z_m^\eta\hsparen{0,x,y}}_*\hsparen{\Prob}\dott
\end{equation}}
\argument{
 \lref{primitive-branch-law};
 the assumption that $\mathbf Y$, $\mathcal Z$, and $\boldsymbol{\mathsf F}$ are measurable;
 the assumption that for all $\varrho\in\Theta$, $t\in\hsbrackets{0,T}$, $x,y\in\R^d$ with $\chi=1$ it holds that
 $Y_1^\varrho\hsparen{t,x}=\mathbf Y\hsparen{t,x,\boldsymbol{\xi}^{\hsparen{\varrho,0}}}
 +t\boldsymbol{\mathsf F}\hsparen{\boldsymbol{\xi}^{\hsparen{\varrho,1}}}\mathbf e$
 and $Z_1^\varrho\hsparen{t,x,y}=\mathcal Z\hsparen{t,x,y,\boldsymbol{\xi}^{\hsparen{\varrho,0}}}$;
}{that for all $\varrho,\eta\in\Theta$, $t\in\hsbrackets{0,T}$, $x,y\in\R^d$ with $\chi=1$ it holds that
\begin{equation}\llabel{first-step-address-laws}
 \hsparen{Y_1^\varrho\hsparen{t,x},Z_1^\varrho\hsparen{t,x,y}}_*\hsparen{\Prob}
 =\hsparen{Y_1^\eta\hsparen{t,x},Z_1^\eta\hsparen{t,x,y}}_*\hsparen{\Prob}\dott
\end{equation}}
\argument{
 \cref{set:analytic:seeds.extensions};
 \cref{set:rec:scheme.relative-seeds};
 \cref{set:rec:scheme.coefficient-evaluation};
 \cref{set:rec:scheme.eq:rec:Q};
 \lref{regular-depth-set};
 \lref{primitive-branch-law};
 the assumption that $\mathbf Y$ and $\mathcal Z$ are measurable;
 the assumption that for all $\varrho\in\Theta$ it holds that $\mathscr P^\varrho$ and $\mathscr Q^\varrho$ are independent;
 the assumption that for all $r\in\hsset{1,2,\ldots,n}$, $\varrho\in\Theta$ it holds that
 $\hsbrackets{0,T}\times\R^d\times\hsparen{\R^{d+1}}^\N\times\Omega
 \ni\hsparen{s,z,a,\omega}\mapsto
 \boldsymbol{\mathsf K}_r\hsparen{s,z,a,\boldsymbol{\xi}^{\hsparen{\varrho,1}}\hsparen{\omega}}
 \in\R^d\times\R^{d+1}$ is
 $\hsparen{\mathcal B\hsparen{\hsbrackets{0,T}\times\R^d}
 \otimes\mathcal B\hsparen{\R^{d+1}}^{\otimes\N}\otimes\mathscr P^\varrho}$-measurable;
 the assumption that for all $\varrho\in\Theta$, $t\in\hsopenclosed{0,T}$, $x\in\R^d$ it holds that
 $X^\varrho\hsparen{t,x}=x+\hsbrackets{2t\hsparen{1-V^\varrho}}^{1/2}\mathfrak G^\varrho$;
 Fubini's theorem;
}{that for all $m\in\mathbf J\cap\hsset{0,1,\ldots,n-1}$, $\varrho,\eta\in\Theta$,
 $t\in\hsopenclosed{0,T}$, $x,y\in\R^d$ it holds that
\begin{equation}\llabel{recursive-address-laws}
\begin{aligned}
 &\hsparen[\big]{V^\varrho,\mathfrak G^\varrho,
 \mathbf Y\hsparen{t,x,\boldsymbol{\xi}^{\hsparen{\varrho,0}}},
 \mathcal Z\hsparen{t,x,y,\boldsymbol{\xi}^{\hsparen{\varrho,0}}},
 \mathbf Q_m^\varrho\hsparen{t,x}}_*\hsparen{\Prob}\\
 &=\hsparen[\big]{V^\eta,\mathfrak G^\eta,
 \mathbf Y\hsparen{t,x,\boldsymbol{\xi}^{\hsparen{\eta,0}}},
 \mathcal Z\hsparen{t,x,y,\boldsymbol{\xi}^{\hsparen{\eta,0}}},
 \mathbf Q_m^\eta\hsparen{t,x}}_*\hsparen{\Prob}\dott
\end{aligned}
\end{equation}}
\argument{
 \cref{set:rec:scheme.eq:rec:Z};
 \cref{set:rec:scheme.eq:rec:D};
 \lref{regular-depth-set};
 \lref{measurable-successors};
 \lref{zero-time-address-laws};
 \lref{first-step-address-laws};
 \lref{recursive-address-laws};
 the assumption that $\chi\in\hsset{0,1}$;
}{that
\begin{equation}\llabel{regular-depths}
 \hsset{m+1\colon m\in\mathbf J\cap\hsset{0,1,\ldots,n-1}}\subseteq\mathbf J\dott
\end{equation}}
\argument{
 \lref{regular-depth-set};
 the assumption that for all $\varrho\in\Theta$ it holds that $Y_0^\varrho=0$ and $Z_0^\varrho=0$;
}{that \llabel{regular-depth-base}$0\in\mathbf J$\dott}
\argument{
 \lref{regular-depth-set};
 \lref{regular-depths};
 \lref{regular-depth-base};
 induction;
}{that
\begin{equation}\llabel{all-depths}
 \mathbf J=\hsset{0,1,\ldots,n}\dott
\end{equation}}
\argument{
 \cref{set:rec:data.eq:rec:data-smoothness};
 \cref{set:rec:data.eq:rec:picard};
 \cref{lem:rec:deterministic.smoothness} in \cref{lem:rec:deterministic};
 \lref{scalar-source};
 \lref{eq:rec:parameter-source};
 Fubini's theorem;
 the chain rule;
 induction;
}{that for all $m\in\hsset{0,1,\ldots,n-1}$, $s\in\hsbrackets{0,T}$,
$\alpha\in\hsparen{\N_0}^d$ it holds that $f_m$ is measurable, that
$f_m\hsparen{s,\cdot}\in C^\infty\hsparen{\R^d,\R^{d+1}}$, and that
\begin{equation}\llabel{source-regularity}
 \sup_{r\in\hsbrackets{0,T},\,y\in\R^d}
 \hsabs{\hsparen{\partial^\alpha\hsbrackets{f_m\hsparen{r,\cdot}}}\hsparen{y}}<\infty\dott
\end{equation}}
\argument{
 \cref{lem:analytic:heat-differentiation}
 (applied for every $m\in\hsset{0,1,\ldots,n-1}$ with $h\curvearrowleft\varphi$,
 $k\curvearrowleft\hsparen{\hsopenclosed{0,T}\times\R^d\ni\hsparen{s,y}
 \mapsto h_{m,s}\hsparen{y}\in\R}$,
 $u\curvearrowleft v_{m+1}$
 in the notation of \cref{lem:analytic:heat-differentiation});
 \cref{set:rec:data.eq:rec:data-smoothness};
 \cref{set:rec:data.eq:rec:picard};
 \lref{scalar-source};
 \lref{eq:rec:parameter-source};
 \lref{source-regularity};
}{that for all $m\in\hsset{0,1,\ldots,n-1}$, $t\in\hsbrackets{0,T}$, $x,y\in\R^d$ it holds that
\begin{equation}\llabel{deterministic-successor}
\begin{gathered}
 z_{m+1}\hsparen{t,x}
 =\hsparen{\hsparen{\heatP_t\varphi}\hsparen{x},
 \hsparen{\heatP_t\grad{\varphi}}\hsparen{x}}
 +\int_0^t\hsparen{\heatP_{t-s}f_m\hsparen{s,\cdot}}\hsparen{x}\dd s\\
 \text{and}\qquad
 \hsparen{\mathbb{D}_y\hsbrackets{z_{m+1}\hsparen{t,\cdot}}}\hsparen{x}
 =\hsparen{\hsparen{\mathbb{D}_y\heatP_t\varphi}\hsparen{x},
 \hsparen{\mathbb{D}_y\heatP_t\grad{\varphi}}\hsparen{x}}
 +\int_0^t\hsparen{\mathbb{D}_y\hsbrackets{\heatP_{t-s}f_m\hsparen{s,\cdot}}}\hsparen{x}\dd s\dott
\end{gathered}
\end{equation}}
\argument{
 \cref{set:rec:data.eq:rec:picard};
 \cref{set:rec:modules.eq:rec:heat-interface-state};
 \cref{set:rec:scheme.addressed-observation-laws};
 the assumption that for all $m\in\hsset{1,2,\ldots,n}$, $\varrho\in\Theta$, $x,y\in\R^d$ it holds that
 $Y_m^\varrho\hsparen{0,x}=\mathbf Y\hsparen{0,x,\boldsymbol{\xi}^{\hsparen{\varrho,0}}}$
 and $Z_m^\varrho\hsparen{0,x,y}=0$;
}{that for all $m\in\hsset{1,2,\ldots,n}$, $\varrho\in\Theta$, $x,y\in\R^d$ it holds that
\begin{equation}\llabel{initial-means}
 \E\hsbrackets{Y_m^\varrho\hsparen{0,x}}=z_m\hsparen{0,x}
 \qquad\text{and}\qquad
 \E\hsbrackets{Z_m^\varrho\hsparen{0,x,y}}=0\dott
\end{equation}}
\argument{
 \cref{set:rec:data.eq:rec:picard};
 \cref{set:rec:modules.eq:rec:heat-interface-state};
 \cref{set:rec:modules.eq:rec:heat-interface-mark};
 \cref{set:rec:modules.eq:rec:first-source-interface};
 \cref{set:rec:scheme.addressed-observation-laws};
 \lref{scalar-source};
 \lref{eq:rec:parameter-source};
 \lref{deterministic-successor};
 the assumption that for all $t\in\hsbrackets{0,T}$, $x\in\R^d$, $w\in\R^{d+1}$ with $\chi=1$ it holds that
 $\Phi\hsparen{t,x,w}=\Phi\hsparen{0,0,w}$;
 the assumption that for all $\varrho\in\Theta$, $t\in\hsbrackets{0,T}$, $x,y\in\R^d$ with $\chi=1$ it holds that
 $Y_1^\varrho\hsparen{t,x}=\mathbf Y\hsparen{t,x,\boldsymbol{\xi}^{\hsparen{\varrho,0}}}
 +t\boldsymbol{\mathsf F}\hsparen{\boldsymbol{\xi}^{\hsparen{\varrho,1}}}\mathbf e$
 and $Z_1^\varrho\hsparen{t,x,y}=\mathcal Z\hsparen{t,x,y,\boldsymbol{\xi}^{\hsparen{\varrho,0}}}$;
}{that for all $\varrho\in\Theta$, $t\in\hsopenclosed{0,T}$, $x,y\in\R^d$ with $\chi=1$ it holds that
\begin{equation}\llabel{direct-first-means}
\begin{gathered}
 \E\hsbrackets{Y_1^\varrho\hsparen{t,x}}
 =\hsparen{\hsparen{\heatP_t\varphi}\hsparen{x},\hsparen{\heatP_t\grad{\varphi}}\hsparen{x}}
 +t\Phi\hsparen{0,0,0}\mathbf e=z_1\hsparen{t,x}
 \\
 \text{and}\qquad
 \E\hsbrackets{Z_1^\varrho\hsparen{t,x,y}}
 =\sqrt t\,\hsparen{\mathbb{D}_y\hsbrackets{z_1\hsparen{t,\cdot}}}\hsparen{x}\dott
\end{gathered}
\end{equation}}
We claim that for all $m\in\hsset{0,1,\ldots,n}$, $\varrho\in\Theta$,
$t\in\hsbrackets{0,T}$, $x,y\in\R^d$ it holds that
\begin{equation}\llabel{induction-claim}
 \E\hsbrackets{Y_m^\varrho\hsparen{t,x}}=z_m\hsparen{t,x}
 \qquad\text{and}\qquad
 \E\hsbrackets{Z_m^\varrho\hsparen{t,x,y}}
 =\sqrt t\,\hsparen{\mathbb{D}_y\hsbrackets{z_m\hsparen{t,\cdot}}}\hsparen{x}.
\end{equation}
We prove \lref{induction-claim} by induction on $m\in\hsset{0,1,\ldots,n}$.
For the base case $m=0$:
\startnewargseq
\argument{
 \cref{set:rec:data.eq:rec:picard};
 the assumption that for all $\varrho\in\Theta$ it holds that $Y_0^\varrho=0$ and $Z_0^\varrho=0$;
}{that for all $\varrho\in\Theta$, $t\in\hsbrackets{0,T}$, $x,y\in\R^d$ it holds that
\begin{equation}\llabel{induction-base}
 \E\hsbrackets{Y_0^\varrho\hsparen{t,x}}=z_0\hsparen{t,x}=0
 \qquad\text{and}\qquad
 \E\hsbrackets{Z_0^\varrho\hsparen{t,x,y}}
 =\sqrt t\,\hsparen{\mathbb{D}_y\hsbrackets{z_0\hsparen{t,\cdot}}}\hsparen{x}=0\dott
\end{equation}}
This proves \lref{induction-claim} in the base case $m=0$.
For the induction step we assume that there exists $k\in\hsset{0,1,\ldots,n-1}$ which satisfies for all
$\eta\in\Theta$, $s\in\hsbrackets{0,T}$, $y,a\in\R^d$ that
\begin{equation}\llabel{induction-hypothesis}
 \E\hsbrackets{Y_k^\eta\hsparen{s,y}}=z_k\hsparen{s,y}
 \qquad\text{and}\qquad
 \E\hsbrackets{Z_k^\eta\hsparen{s,y,a}}
 =\sqrt s\,\hsparen{\mathbb{D}_a\hsbrackets{z_k\hsparen{s,\cdot}}}\hsparen{y}\ifnocf.
\end{equation}
\cfload[.]
\startnewargseq
\argument{
 \cref{set:rec:data.eq:rec:picard};
 \cref{set:rec:data.eq:rec:clampedH};
 \cref{lem:rec:deterministic.eq:rec:region};
 \cref{set:rec:modules.eq:rec:sampler-interface};
 \cref{set:rec:scheme.relative-seeds};
 \cref{set:rec:scheme.coefficient-seed-realization};
 \lref{moment-assumptions};
 \lref{coefficient-functions};
 \lref{regular-depth-set};
 \lref{all-depths};
 \lref{induction-hypothesis};
 the assumption that $R>\hsbrackets[\big]{\hsparen{G_0+TB}^2+
 \hsparen{G_1+2\hsparen{T/\pi}^{1/2}B}^2}^{1/2}$;
 the assumption that for all $w\in\R^{d+1}$ with $\hsabs{w}\le R$ it holds that
 $\mathfrak C\hsparen{w}=w$;
 the assumption that for all $\varrho\in\Theta$ it holds that
 $\mathscr P^\varrho$ and $\mathscr Q^\varrho$ are independent;
 the fact that for all $\varrho\in\Theta$, $s\in\hsbrackets{0,T}$, $y\in\R^d$
 it holds that $Y_k^{\hsparen{\varrho,1,0,i}}\hsparen{s,y}$, $i\in\N$, are \iid;
 the fact that for all $\varrho\in\Theta$, $s\in\hsbrackets{0,T}$, $y\in\R^d$
 it holds that $\sigma\hsparen{Y_k^{\hsparen{\varrho,1,0,i}}\hsparen{s,y}\colon i\in\N}
 \subseteq\mathscr Q^\varrho$;
 H\"older's inequality;
}{that for all $\varrho\in\Theta$, $s\in\hsbrackets{0,T}$, $y\in\R^d$ it holds that
\begin{equation}\llabel{deterministic-coefficient-mean}
 \E\hsbrackets[\Big]{\boldsymbol{\mathsf K}_{k+1}\hsparen[\big]{s,y,
 \hsparen[\big]{Y_k^{\hsparen{\varrho,1,0,i}}\hsparen{s,y}}_{i\in\N},
 \boldsymbol{\xi}^{\hsparen{\varrho,1}}}}
 =H\hsparen{s,y,z_k\hsparen{s,y}}
 =\hsparen[\big]{\phi\hsparen{s,y,z_k\hsparen{s,y}},
 \psi\hsparen{s,y,z_k\hsparen{s,y}}}
\end{equation}
and
\begin{equation}\llabel{deterministic-coefficient-integrability}
 \E\hsbrackets[\Big]{\hsabs[\big]{\boldsymbol{\mathsf K}_{k+1}\hsparen[\big]{s,y,
 \hsparen[\big]{Y_k^{\hsparen{\varrho,1,0,i}}\hsparen{s,y}}_{i\in\N},
 \boldsymbol{\xi}^{\hsparen{\varrho,1}}}}}
 \le A_1\dott
\end{equation}}
\argument{
 \cref{set:rec:scheme.relative-seeds};
 \cref{set:rec:scheme.coefficient-evaluation};
 \lref{regular-depth-set};
 \lref{all-depths};
 \lref{deterministic-coefficient-mean};
 \lref{deterministic-coefficient-integrability};
 the assumption that for all $\varrho\in\Theta$ it holds that
 $V^\varrho$, $\mathfrak G^\varrho$, and
 $\hsparen{\xi_{r,b}^\eta}_{\hsparen{\eta,r,b}\in
 \hsparen{\mathfrak T_\varrho\backslash\hsset{\varrho}}\times\N\times\hsset{0,1}}$
 are independent;
 the assumption that for all $\varrho\in\Theta$, $t\in\hsopenclosed{0,T}$, $x\in\R^d$
 it holds that $X^\varrho\hsparen{t,x}
 =x+\hsbrackets{2t\hsparen{1-V^\varrho}}^{1/2}\mathfrak G^\varrho$;
 the fact that for all $\varrho\in\Theta$ it holds that
 $\hsbrackets{0,T}\times\R^d\times\Omega\ni\hsparen{s,y,\omega}\mapsto
 \boldsymbol{\mathsf K}_{k+1}\hsparen[\big]{s,y,
 \hsparen{Y_k^{\hsparen{\varrho,1,0,i}}\hsparen{s,y,\omega}}_{i\in\N},
 \boldsymbol{\xi}^{\hsparen{\varrho,1}}\hsparen{\omega}}
 \in\R^d\times\R^{d+1}$ is
 $\hsparen{\mathcal B\hsparen{\hsbrackets{0,T}\times\R^d}
 \otimes\mathcal F^{\hsparen{\varrho,1}}}/\mathcal B\hsparen{\R^d\times\R^{d+1}}$-measurable;
 Fubini's theorem;
}{that for all $\varrho\in\Theta$, $t\in\hsopenclosed{0,T}$, $x\in\R^d$ it holds that
\begin{equation}\llabel{eq:conditional-coefficient-mean}
\begin{aligned}
 &\E\hsbrackets{\hsparen{\mathfrak B_k^\varrho\hsparen{t,x},
 \mathfrak R_k^\varrho\hsparen{t,x}}\mid tV^\varrho,X^\varrho\hsparen{t,x}}\\
 &=\hsparen[\big]{
 \phi\hsparen{tV^\varrho,X^\varrho\hsparen{t,x},z_k\hsparen{tV^\varrho,X^\varrho\hsparen{t,x}}},
 \psi\hsparen{tV^\varrho,X^\varrho\hsparen{t,x},z_k\hsparen{tV^\varrho,X^\varrho\hsparen{t,x}}}}
\end{aligned}
\end{equation}
and
\begin{equation}\llabel{conditional-coefficient-integrability}
 \E\hsbrackets[\big]{\hsabs{\hsparen{\mathfrak B_k^\varrho\hsparen{t,x},
 \mathfrak R_k^\varrho\hsparen{t,x}}}\mid tV^\varrho,X^\varrho\hsparen{t,x}}
 \le A_1\dott
\end{equation}}
\argument{
 \cref{lem:rec:deterministic.smoothness} in \cref{lem:rec:deterministic};
 \lref{moment-assumptions};
 \lref{regular-depth-set};
 \lref{all-depths};
 \lref{induction-hypothesis};
 \lref{eq:conditional-coefficient-mean};
 \lref{conditional-coefficient-integrability};
 the assumption that for all $\varrho\in\Theta$, $t\in\hsopenclosed{0,T}$, $x\in\R^d$
 it holds that $\hsparen{\mathfrak B_k^\varrho\hsparen{t,x},
 \mathfrak R_k^\varrho\hsparen{t,x}}$ is
 $\sigma\hsparen{V^\varrho,\mathfrak G^\varrho,\mathcal F^{\hsparen{\varrho,1}}}$-measurable;
 the fact that for all $\varrho\in\Theta$ it holds that
 $\mathcal F^{\hsparen{\varrho,2}}$ and
 $\sigma\hsparen{V^\varrho,\mathfrak G^\varrho,\mathcal F^{\hsparen{\varrho,1}}}$
 are independent;
 the fact that for all $s\in\hsbrackets{0,T}$, $y\in\R^d$ it holds that
 $\R^d\ni a\mapsto
 \hsparen{\mathbb{D}_a\hsbrackets{z_k\hsparen{s,\cdot}}}\hsparen{y}\in\R^{d+1}$ is linear;
 H\"older's inequality;
 Fubini's theorem;
 the tower property of conditional expectation;
}{that for all $\varrho\in\Theta$, $t\in\hsopenclosed{0,T}$, $x\in\R^d$ it holds that
\begin{equation}\llabel{eq:conditional-direction-mean}
\begin{aligned}
 &\E\hsbrackets[\Big]{Z_k^{\hsparen{\varrho,2}}\hsparen{
 tV^\varrho,X^\varrho\hsparen{t,x},\mathfrak B_k^\varrho\hsparen{t,x}}
 \mid tV^\varrho,X^\varrho\hsparen{t,x}}\\
 &=\hsparen{tV^\varrho}^{1/2}\,
 \hsparen{\mathbb{D}_{\phi\hsparen{tV^\varrho,X^\varrho\hsparen{t,x},
 z_k\hsparen{tV^\varrho,X^\varrho\hsparen{t,x}}}}
 \hsbrackets{z_k\hsparen{tV^\varrho,\cdot}}}\hsparen{X^\varrho\hsparen{t,x}}
\end{aligned}
\end{equation}
and
\begin{equation}\llabel{conditional-directional-integrability}
 \E\hsbrackets[\Big]{\hsabs{Z_k^{\hsparen{\varrho,2}}\hsparen{
 tV^\varrho,X^\varrho\hsparen{t,x},\mathfrak B_k^\varrho\hsparen{t,x}}}
 \mid tV^\varrho,X^\varrho\hsparen{t,x}}\le A_1A_2\dott
\end{equation}}
\argument{
 \cref{set:rec:data.eq:rec:picard};
 \cref{lem:rec:deterministic.smoothness} in \cref{lem:rec:deterministic}
 (applied for every $s\in\hsbrackets{0,T}$, $y\in\R^d$ with
 $t\curvearrowleft s$, $v\curvearrowleft v_k\hsparen{s,\cdot}$,
 $z\curvearrowleft z_k\hsparen{s,\cdot}$, $x\curvearrowleft y$
 in the notation of \cref{lem:rec:deterministic});
 \cref{lem:rec:deterministic.eq:rec:flux};
 \cref{set:rec:scheme.eq:rec:Q};
 \lref{coefficient-functions};
 \lref{eq:rec:parameter-source};
 \lref{eq:conditional-coefficient-mean};
 \lref{conditional-coefficient-integrability};
 \lref{eq:conditional-direction-mean};
 \lref{conditional-directional-integrability};
 the fact that $\operatornorm{\mathsf Q}_{\mathrm{op}}\le1$;
 the triangle inequality;
}{that for all $\varrho\in\Theta$, $t\in\hsopenclosed{0,T}$, $x\in\R^d$ it holds that
\begin{equation}\llabel{eq:rec:source-mean}
 \E\hsbrackets{\mathbf Q_k^\varrho\hsparen{t,x}
 \mid tV^\varrho,X^\varrho\hsparen{t,x}}
 =\hsparen{tV^\varrho}^{1/2}\,f_k\hsparen{tV^\varrho,X^\varrho\hsparen{t,x}}
\end{equation}
and
\begin{equation}\llabel{conditional-source-integrability}
 \E\hsbrackets{\hsabs{\mathbf Q_k^\varrho\hsparen{t,x}}
 \mid tV^\varrho,X^\varrho\hsparen{t,x}}
 \le A_1\hsparen{\hsparen{tV^\varrho}^{1/2}+A_2}\dott
\end{equation}}
\argument{
 \lref{conditional-source-integrability};
 the assumption that for all $\varrho\in\Theta$, $t\in\hsopenclosed{0,T}$, $x\in\R^d$
 it holds that $X^\varrho\hsparen{t,x}
 =x+\hsbrackets{2t\hsparen{1-V^\varrho}}^{1/2}\mathfrak G^\varrho$;
 the assumption that for all $\varrho\in\Theta$, $\omega\in\Omega$ it holds that
 $V^\varrho\hsparen{\omega}\in\hsparen{0,1}$;
 the assumption that for all $\varrho\in\Theta$ it holds that $\mathfrak G^\varrho$ is a standard normal \RV;
 the fact that for all $\varrho\in\Theta$, $t\in\hsopenclosed{0,T}$, $x\in\R^d$
 it holds that $\sigma\hsparen{tV^\varrho,X^\varrho\hsparen{t,x}}
 =\sigma\hsparen{V^\varrho,\mathfrak G^\varrho}$;
 the tower property of conditional expectation;
}{that for all $\varrho\in\Theta$, $t\in\hsopenclosed{0,T}$, $x,y\in\R^d$ it holds that
\begin{equation}\llabel{weighted-source-integrability}
\begin{gathered}
 \E\hsbrackets{\hsbrackets{t\hsparen{1-V^\varrho}}^{1/2}\,
 \hsabs{\mathbf Q_k^\varrho\hsparen{t,x}}}
 \le\sqrt T A_1\hsparen{\sqrt T+A_2}\\
 \text{and}\qquad
 \E\hsbrackets{\hsabs{\hsinner{y,\mathfrak G^\varrho}}\,
 \hsabs{\mathbf Q_k^\varrho\hsparen{t,x}}}
 \le\hsparen{2/\pi}^{1/2}\,A_1\hsparen{\sqrt T+A_2}\hsabs{y}<\infty\dott
\end{gathered}
\end{equation}}
\argument{
 \cref{lem:analytic:heat-h}
 (applied for every $\varrho\in\Theta$, $s\in\hsbrackets{0,T}$,
 $r\in\hsparen{0,\infty}$, $i\in\hsset{1,2,\ldots,d+1}$ with
 $\mathcal F\curvearrowleft\mathcal S$, $G\curvearrowleft\mathfrak G^\varrho$,
 $h\curvearrowleft\hsparen{\R^d\ni y\mapsto\coord{f_k\hsparen{s,y}}{i}\in\R}$,
 $k\curvearrowleft0$, $m\curvearrowleft0$, $t\curvearrowleft r$
 in the notation of \cref{lem:analytic:heat-h});
 \lref{source-regularity};
 the assumption that for all $\varrho\in\Theta$ it holds that
 $\mathfrak G^\varrho$ is a standard normal \RV;
}{that for all $\varrho\in\Theta$, $s\in\hsbrackets{0,T}$, $r\in\hsparen{0,\infty}$,
$x,y\in\R^d$ it holds that
\begin{equation}\llabel{source-heat-identities}
\begin{gathered}
 \hsparen{\heatP_r f_k\hsparen{s,\cdot}}\hsparen{x}
 =\E\hsbrackets{f_k\hsparen{s,x+\sqrt{2r}\,\mathfrak G^\varrho}}\\
 \text{and}\qquad
 \hsparen{\mathbb{D}_y\hsbrackets{\heatP_r f_k\hsparen{s,\cdot}}}\hsparen{x}
 =\frac{\E\hsbrackets{\hsinner{y,\mathfrak G^\varrho}
 f_k\hsparen{s,x+\sqrt{2r}\,\mathfrak G^\varrho}}}{\sqrt{2r}}\dott
\end{gathered}
\end{equation}}
\argument{
 \cref{set:rec:modules.eq:rec:heat-interface-state};
 \cref{set:rec:scheme.addressed-observation-laws};
 \cref{set:rec:scheme.eq:rec:Z};
 \lref{deterministic-successor};
 \lref{eq:rec:source-mean};
 \lref{weighted-source-integrability};
 \lref{source-heat-identities};
 the assumption that for all $\varrho\in\Theta$ it holds that
 $\hsparen{V^\varrho}_*\hsparen{\Prob}=\operatorname{Beta}\hsparen{1/2,1/2}$;
 the assumption that for all $\varrho\in\Theta$ it holds that
 $V^\varrho$ and $\mathfrak G^\varrho$ are independent;
 the assumption that for all $\varrho\in\Theta$, $t\in\hsopenclosed{0,T}$, $x\in\R^d$
 it holds that $X^\varrho\hsparen{t,x}
 =x+\hsbrackets{2t\hsparen{1-V^\varrho}}^{1/2}\mathfrak G^\varrho$;
 the fact that for all $\varrho\in\Theta$, $t\in\hsopenclosed{0,T}$,
 $E\in\mathcal B\hsparen{\hsparen{0,t}}$ it holds that
 $\hsparen{tV^\varrho}_*\hsparen{\Prob}\hsparen{E}
 =\int_E\frac{1}{\pi\sqrt{s\hsparen{t-s}}}\dd s$;
 Fubini's theorem;
 the tower property of conditional expectation;
}{that for all $\varrho\in\Theta$, $t\in\hsopenclosed{0,T}$, $x\in\R^d$
 with $\hsparen{\chi=0}\lor\hsparen{k\ge1}$ it holds that
\begin{equation}\llabel{eq:rec:vector-mean}
\begin{aligned}
 \E\hsbrackets{Y_{k+1}^\varrho\hsparen{t,x}}
 &=\hsparen{\hsparen{\heatP_t\varphi}\hsparen{x},
 \hsparen{\heatP_t\grad{\varphi}}\hsparen{x}}
 +\pi\E\hsbrackets{\hsparen{tV^\varrho}^{1/2}\hsbrackets{t\hsparen{1-V^\varrho}}^{1/2}
 f_k\hsparen{tV^\varrho,X^\varrho\hsparen{t,x}}}\\
 &=\hsparen{\hsparen{\heatP_t\varphi}\hsparen{x},
 \hsparen{\heatP_t\grad{\varphi}}\hsparen{x}}
 +\int_0^t\E\hsbrackets{f_k\hsparen{s,x+\sqrt{2\hsparen{t-s}}\,\mathfrak G^\varrho}}\dd s\\
 &=\hsparen{\hsparen{\heatP_t\varphi}\hsparen{x},
 \hsparen{\heatP_t\grad{\varphi}}\hsparen{x}}
 +\int_0^t\hsparen{\heatP_{t-s}f_k\hsparen{s,\cdot}}\hsparen{x}\dd s
 =z_{k+1}\hsparen{t,x}\dott
\end{aligned}
\end{equation}}
\argument{
 \cref{set:rec:modules.eq:rec:heat-interface-mark};
 \cref{set:rec:scheme.addressed-observation-laws};
 \cref{set:rec:scheme.eq:rec:D};
 \lref{deterministic-successor};
 \lref{eq:rec:source-mean};
 \lref{weighted-source-integrability};
 \lref{source-heat-identities};
 the assumption that for all $\varrho\in\Theta$ it holds that
 $\hsparen{V^\varrho}_*\hsparen{\Prob}=\operatorname{Beta}\hsparen{1/2,1/2}$;
 the assumption that for all $\varrho\in\Theta$ it holds that
 $V^\varrho$ and $\mathfrak G^\varrho$ are independent;
 the assumption that for all $\varrho\in\Theta$, $t\in\hsopenclosed{0,T}$, $x\in\R^d$
 it holds that $X^\varrho\hsparen{t,x}
 =x+\hsbrackets{2t\hsparen{1-V^\varrho}}^{1/2}\mathfrak G^\varrho$;
 the fact that for all $\varrho\in\Theta$, $t\in\hsopenclosed{0,T}$,
 $E\in\mathcal B\hsparen{\hsparen{0,t}}$ it holds that
 $\hsparen{tV^\varrho}_*\hsparen{\Prob}\hsparen{E}
 =\int_E\frac{1}{\pi\sqrt{s\hsparen{t-s}}}\dd s$;
 Fubini's theorem;
 the tower property of conditional expectation;
}{that for all $\varrho\in\Theta$, $t\in\hsopenclosed{0,T}$, $x,y\in\R^d$
 with $\hsparen{\chi=0}\lor\hsparen{k\ge1}$ it holds that
\begin{equation}\llabel{eq:mark-mean}
\begin{aligned}
 &\E\hsbrackets{Z_{k+1}^\varrho\hsparen{t,x,y}}
 =\sqrt t\,\hsparen{\hsparen{\mathbb{D}_y\heatP_t\varphi}\hsparen{x},
 \hsparen{\mathbb{D}_y\heatP_t\grad{\varphi}}\hsparen{x}}+\frac{\pi\sqrt t}{\sqrt2}
 \E\hsbrackets{\hsinner{y,\mathfrak G^\varrho}\hsparen{tV^\varrho}^{1/2}
 f_k\hsparen{tV^\varrho,X^\varrho\hsparen{t,x}}}\\
 &=\sqrt t\,\hsparen{\hsparen{\mathbb{D}_y\heatP_t\varphi}\hsparen{x},
 \hsparen{\mathbb{D}_y\heatP_t\grad{\varphi}}\hsparen{x}}
 +\sqrt t\int_0^t
 \frac{\E\hsbrackets{\hsinner{y,\mathfrak G^\varrho}
 f_k\hsparen{s,x+\sqrt{2\hsparen{t-s}}\,\mathfrak G^\varrho}}}
 {\sqrt{2\hsparen{t-s}}}\dd s\\
 &=\sqrt t\,\hsparen{\hsparen{\mathbb{D}_y\heatP_t\varphi}\hsparen{x},
 \hsparen{\mathbb{D}_y\heatP_t\grad{\varphi}}\hsparen{x}}
 +\sqrt t\int_0^t\hsparen{\mathbb{D}_y\hsbrackets{\heatP_{t-s}f_k\hsparen{s,\cdot}}}\hsparen{x}\dd s\\
 &=\sqrt t\,\hsparen{\mathbb{D}_y\hsbrackets{z_{k+1}\hsparen{t,\cdot}}}\hsparen{x}\dott
\end{aligned}
\end{equation}}
\argument{
 \lref{initial-means};
 \lref{direct-first-means};
 \lref{eq:rec:vector-mean};
 \lref{eq:mark-mean};
 the assumption that $\chi\in\hsset{0,1}$;
}{that for all $\varrho\in\Theta$, $t\in\hsbrackets{0,T}$, $x,y\in\R^d$ it holds that
\begin{equation}\llabel{induction-step}
\begin{gathered}
 \E\hsbrackets{Y_{k+1}^\varrho\hsparen{t,x}}=z_{k+1}\hsparen{t,x}
 \qquad\text{and}\qquad
 \E\hsbrackets{Z_{k+1}^\varrho\hsparen{t,x,y}}
 =\sqrt t\,\hsparen{\mathbb{D}_y\hsbrackets{z_{k+1}\hsparen{t,\cdot}}}\hsparen{x}\dott
\end{gathered}
\end{equation}}
\argument{
 \lref{induction-base};
 \lref{induction-step};
 induction;
}{\lref{induction-claim}\dott}
\startnewargseq
\argument{
 \lref{induction-claim};
}{\lref{eq:rec:exact-means}\dott}
\end{aproof}

\begin{athm}{corollary}{cor:rec:convergence}
Assume \cref{set:rec:scheme}, assume for all $j\in\hsset{0,1,\ldots,n}$,
$\vartheta\in\Theta$, $t\in\hsbrackets{0,T}$, $x,y\in\R^d$ that
$\LpNorm{Y_j^\vartheta\hsparen{t,x}}_{L^{2-\theta j/n}\hsparen{\Prob;\R^{d+1}}}\le A_2$ and
\begin{equation}\llabel{moment-assumptions}
 \LpNorm{Z_j^\vartheta\hsparen{t,x,y}}_{L^{2-\theta j/n}\hsparen{\Prob;\R^{d+1}}}
 \le A_2\hsabs{y},
\end{equation}
let $u=\hsparen{u\hsparen{t,x}}_{\hsparen{t,x}\in\hsbrackets{0,T}\times\R^d}
\colon\hsbrackets{0,T}\times\R^d\to\R$ be a \mildsolution\ solution of $\hsparen{\Phi,\varphi}$,
and let $\mathfrak a,\mathfrak b\in\hsclosedopen{1,\infty}$ satisfy
\begin{equation}\llabel{constants}
 \mathfrak a=\max\hsset[\Big]{1,
 \hsbrackets[\big]{\hsparen{G_0+TB}^2+\hsparen{G_1+2B\pi^{-1/2}\sqrt T}^2}^{1/2}}
 \quad\text{and}\quad
 \mathfrak b=\max\hsset{1,L_1\hsparen{\sqrt\pi T+\sqrt T}}\ifnocf.
\end{equation}
\cfload[.]
Then
\begin{enumerate}[label=(\roman*)]
\item\llabel{pair} it holds that
\begin{equation}\llabel{eq:rec:factorial}
 \sup_{x\in\R^d}\hsabs[\big]{\E\hsbrackets{Y_n^{\hsparen{0}}\hsparen{T,x}}
 -\hsparen{u\hsparen{T,x},\hsparen{\grad[x]{u}}\hsparen{T,x}}}
 \le\mathfrak a\mathfrak b^n\hsbrackets[\Big]{\Gamma\hsparen[\Big]{1+\frac n2}}^{-1},
\end{equation}
\item\llabel{depth} there exists $\mathfrak d\in\hsparen{0,\infty}$ such that for all $\delta\in\hsparen{0,1}$,
$m\in\N$ with
$m\ge\mathfrak d\hsparen{1+\ln\hsparen{\delta^{-1}}/\ln\hsparen{2+\ln\hsparen{\delta^{-1}}}}$
it holds that $\mathfrak a\mathfrak b^m\hsbrackets{\Gamma\hsparen{1+m/2}}^{-1}\le\delta$, and
\item\llabel{scalar} it holds for all $x\in\R^d$, $a\in\R$, $p\in\R^d$ with
$\E\hsbrackets{Y_n^{\hsparen{0}}\hsparen{T,x}}=\hsparen{a,p}$ that
\begin{equation}\llabel{scalar-error}
 \hsabs{a-u\hsparen{T,x}}
 \le\hsbrackets[\big]{\hsparen{G_0+TB}^2+\hsparen{G_1+2B\pi^{-1/2}\sqrt T}^2}^{1/2}
 \hsparen{L_1}^n{\textstyle\sum_{k=0}^{n-1}\binom{n-1}k T^{n-k/2}
 \hsbrackets[\Big]{\Gamma\hsparen[\big]{1+n-\frac k2}}^{-1}}.
\end{equation}
\end{enumerate}
\cfout
\end{athm}
\begin{aproof}
We claim that for all $j\in\N_0$, $E\in\mathcal B\hsparen{\R}$ it holds that
\begin{equation}\llabel{measurability-claim}
 v_j^{-1}\hsparen{E}\in\mathcal B\hsparen{\hsbrackets{0,T}\times\R^d}.
\end{equation}
We prove \lref{measurability-claim} by induction on $j\in\N_0$.
For the base case $j=0$:
\startnewargseq
\argument{
 \cref{set:rec:data.eq:rec:picard};
}{that for all $E\in\mathcal B\hsparen{\R}$ it holds that
\begin{equation}\llabel{measurability-base}
 v_0^{-1}\hsparen{E}\in\mathcal B\hsparen{\hsbrackets{0,T}\times\R^d}\dott
\end{equation}}
This proves \lref{measurability-claim} in the base case $j=0$.
For the induction step we assume that there exists $\ell\in\N_0$ which satisfies for all
$E\in\mathcal B\hsparen{\R}$ that
\begin{equation}\llabel{measurability-hypothesis}
 v_\ell^{-1}\hsparen{E}\in\mathcal B\hsparen{\hsbrackets{0,T}\times\R^d}\ifnocf.
\end{equation}
\cfload[.]
\startnewargseq
\argument{
 \cref{lem:rec:deterministic.smoothness} in \cref{lem:rec:deterministic};
}{that for all $s\in\hsbrackets{0,T}$, $x,y\in\R^d$ it holds that
\begin{equation}\llabel{difference-quotients}
 \hsparen{\mathbb{D}_y\hsbrackets{v_\ell\hsparen{s,\cdot}}}\hsparen{x}
 =\lim_{r\to\infty}r\hsbrackets[\big]{v_\ell\hsparen{s,x+r^{-1}y}-v_\ell\hsparen{s,x}}\dott
\end{equation}}
\argument{
 \lref{measurability-hypothesis};
 \lref{difference-quotients};
}{that for all $E\in\mathcal B\hsparen{\R^{d+1}}$ it holds that
\begin{equation}\llabel{measurable-lift}
 \hsset[\big]{\hsparen{s,x}\in\hsbrackets{0,T}\times\R^d\colon
 \hsparen{v_\ell\hsparen{s,x},\hsparen{\grad[x]{v_\ell}}\hsparen{s,x}}\in E}
 \in\mathcal B\hsparen{\hsbrackets{0,T}\times\R^d}\dott
\end{equation}}
\argument{
 \cref{set:rec:data.eq:rec:data-smoothness};
 \cref{set:rec:data.eq:rec:picard};
 \lref{measurable-lift}; \cref{lem:analytic:heat-h.gaussian} in \cref{lem:analytic:heat-h};
 the assumption that $\Phi\in C\hsparen{\hsbrackets{0,T}\times\R^d\times\R^{d+1},\R}$;
 the assumption that $\varphi\in C^\infty\hsparen{\R^d,\R}$;
 Fubini's theorem;
}{that for all $E\in\mathcal B\hsparen{\R}$ it holds that
\begin{equation}\llabel{measurability-successor}
 v_{\ell+1}^{-1}\hsparen{E}\in\mathcal B\hsparen{\hsbrackets{0,T}\times\R^d}\dott
\end{equation}}
\argument{
 \lref{measurability-base};
 \lref{measurability-successor};
 induction;
}{\lref{measurability-claim}\dott}
\startnewargseq
\argument{
 \cref{set:rec:data.eq:rec:data-spatial};
 \cref{lem:rec:deterministic.smoothness} in \cref{lem:rec:deterministic};
 \lref{measurability-claim};
 the assumption that $\varphi\in C^\infty\hsparen{\R^d,\R}$;
 the mean value theorem;
}{that for all $j\in\N_0$, $t\in\hsbrackets{0,T}$ it holds that $v_j$ is measurable,
that $v_j\hsparen{t,\cdot}\in C^\infty\hsparen{\R^d,\R}$, and that
\begin{equation}\llabel{deterministic-regularity}
 \lipconstant\hsparen{\varphi}\le G_1\dott
\end{equation}}
\argument{
 \cref{thm:rec:compatibility}
 (applied for every $x\in\R^d$ with $j\curvearrowleft n$,
 $\vartheta\curvearrowleft\hsparen{0}$, $t\curvearrowleft T$,
 $x\curvearrowleft x$, $y\curvearrowleft0$
 in the notation of \cref{thm:rec:compatibility});
 \cref{set:rec:data.eq:rec:picard};
 \lref{moment-assumptions};
}{that for all $x\in\R^d$ it holds that
\begin{equation}\llabel{exact-mean}
 \E\hsbrackets{Y_n^{\hsparen{0}}\hsparen{T,x}}
 =z_n\hsparen{T,x}
 =\hsparen{v_n\hsparen{T,x},\hsparen{\grad[x]{v_n}}\hsparen{T,x}}\dott
\end{equation}}
\argument{
 \cref{set:rec:data.eq:rec:data-smoothness};
 \cref{set:rec:data.eq:rec:data-spatial};
 \cref{set:rec:data.eq:rec:picard};
 \lref{constants};
 \lref{deterministic-regularity};
 \lref{exact-mean};  \cref{lem:analytic:picard-h.mixed-value,lem:analytic:picard-h.factorial}
 in \cref{lem:analytic:picard-h}
 (applied for every $x\in\R^d$ with $d\curvearrowleft d$, $T\curvearrowleft T$,
 $L_1\curvearrowleft B$, $L_2\curvearrowleft L_1$,
 $L_3\curvearrowleft G_0$, $L_4\curvearrowleft G_1$,
 $R\curvearrowleft\hsbrackets{\hsparen{G_0+TB}^2+\hsparen{G_1+2B\pi^{-1/2}\sqrt T}^2}^{1/2}$,
 $A\curvearrowleft\mathfrak b$, $t\curvearrowleft T$, $x\curvearrowleft x$,
 $\Phi\curvearrowleft\Phi$, $g\curvearrowleft\varphi$, $u\curvearrowleft u$,
 $\hsparen{v_j}_{j\in\N_0}\curvearrowleft\hsparen{v_j}_{j\in\N_0}$
 in the notation of \cref{lem:analytic:picard-h});
 the assumption that $\Phi\in C\hsparen{\hsbrackets{0,T}\times\R^d\times\R^{d+1},\R}$;
 the assumption that for all $t\in\hsbrackets{0,T}$ it holds that
 $\Phi\hsparen{t,\cdot,\cdot}\in C^\infty\hsparen{\R^{2d+1},\R}$;
 the assumption that $\varphi\in C^\infty\hsparen{\R^d,\R}$;
 the assumption that
 $\sup_{t\in\hsbrackets{0,T},\,x\in\R^d}\lipconstant\hsparen{\Phi\hsparen{t,x,\cdot}}\le L_1$;
 the assumption that $u$ is a \mildsolution\ solution of $\hsparen{\Phi,\varphi}$;
}{\lref{pair,scalar}\dott}
In the following let $\mathfrak d\in\hsparen{0,\infty}$ satisfy
\begin{equation}\llabel{depth-constant}
 \mathfrak d=4\max\hsset[\Big]{e\mathfrak b^2,\frac{\ln\hsparen{e\mathfrak a}}{\ln2}}\ifnocf.
\end{equation}
\cfload[.]
\startnewargseq
\argument{
 the fact that for all $q\in\hsparen{0,\infty}$ it holds that
 $\Gamma\hsparen{1+q}=\int_0^\infty r^qe^{-r}\dd r$;
 the fact that for all $q\in\hsparen{0,\infty}$, $r\in\hsbrackets{q,1+q}$ it holds that
 $r^qe^{-r}\ge q^qe^{-1-q}$;
 the assumption that $\mathfrak a,\mathfrak b\in\hsclosedopen{1,\infty}$;
}{that for all $m\in\N$ it holds that
\begin{equation}\llabel{gamma-bound}
 \mathfrak a\mathfrak b^m\hsbrackets[\Big]{\Gamma\hsparen[\Big]{1+\frac m2}}^{-1}
 \le\mathfrak a\mathfrak b^m\hsbrackets[\bigg]{\int_{\frac m2}^{1+\frac m2}r^{m/2}e^{-r}\dd r}^{-1}
 \le e\mathfrak a\hsparen[\Big]{\frac{2e\mathfrak b^2}{m}}^{m/2}\dott
\end{equation}}
\argument{
 \lref{depth-constant};
 the assumption that $\mathfrak a,\mathfrak b\in\hsclosedopen{1,\infty}$;
 the fact that for all $r\in\hsclosedopen{0,\infty}$ it holds that
 $0<\ln\hsparen{2+r}\le\hsparen{2+r}^{1/2}\le2+r/\ln\hsparen{2+r}$;
}{that for all $r\in\hsclosedopen{0,\infty}$, $m\in\N$ with
$m\ge\mathfrak d\hsparen{1+r/\ln\hsparen{2+r}}$ it holds that
\begin{equation}\llabel{depth-exponent}
\begin{aligned}
 \frac m2\ln\hsparen[\Big]{\frac{m}{2e\mathfrak b^2}}
 \ge\frac m4\ln\hsparen{2+r}\ge\frac{\mathfrak d}{4}\hsbrackets{r+\ln\hsparen{2+r}}
 \ge r+\ln\hsparen{e\mathfrak a}\dott
\end{aligned}
\end{equation}}
\argument{
 \lref{gamma-bound};
 \lref{depth-exponent};
}{that for all $\delta\in\hsparen{0,1}$, $m\in\N$ with
$m\ge\mathfrak d\hsparen{1+\ln\hsparen{\delta^{-1}}/\ln\hsparen{2+\ln\hsparen{\delta^{-1}}}}$
it holds that
\begin{equation}\llabel{depth-estimate}
 \mathfrak a\mathfrak b^m\hsbrackets[\bigg]{\Gamma\hsparen[\Big]{1+\frac m2}}^{-1}\le\delta\dott
\end{equation}}
\argument{
 \lref{depth-constant};
 \lref{depth-estimate};
}{\lref{depth}\dott}
\end{aproof}

\subsection{Terminal scalar recovery}
\label{sec:rec:terminal}

\begin{athm}{proposition}{prop:rec:terminal}
Assume \cref{set:rec:scheme}, assume for all $j\in\hsset{0,1,\ldots,n}$,
$\vartheta\in\Theta$, $t\in\hsbrackets{0,T}$, $x,y\in\R^d$ that
$\LpNorm{Y_j^\vartheta\hsparen{t,x}}_{L^{2-\theta j/n}\hsparen{\Prob;\R^{d+1}}}\le A_2$ and
\begin{equation}\llabel{state-moment-assumptions}
 \LpNorm{Z_j^\vartheta\hsparen{t,x,y}}_{L^{2-\theta j/n}\hsparen{\Prob;\R^{d+1}}}
 \le A_2\hsabs{y},
\end{equation}
let $\rho\in\hsclosedopen{1,\infty}$, $\zeta\in\hsset{0,1}$,
assume for all $t\in\hsbrackets{0,T}$, $x\in\R^d$, $w\in\R^{d+1}$ with $\zeta=1$
that $A_3\le \rho$ and
\begin{equation}\llabel{autonomous-data}
 \Phi\hsparen{t,x,w}=\Phi\hsparen{0,0,w},
\end{equation}
for every $t\in\hsbrackets{0,T}$, $x\in\R^d$ let
$\phi_n^{t,x}\colon\hsparen{\R^{d+1}}^\Omega\to\R^\Omega$ be a function,
assume for all $t\in\hsbrackets{0,T}$, $x\in\R^d$ and all measurable
$X\colon\Omega\to\R^{d+1}$ with
$\LpNorm{X}_{L^{2-\theta\hsparen{n-1}/n}\hsparen{\Prob;\R^{d+1}}}\le A_2$
that $\phi_n^{t,x}\hsparen{X}$ is measurable,
that $\LpNorm{\phi_n^{t,x}\hsparen{X}}_{L^{2-\theta}\hsparen{\Prob;\R}}\le \rho$,
and that
\begin{equation}\llabel{eq:rec:terminal-interface}
 \E\hsbrackets{\phi_n^{t,x}\hsparen{X}}
 =\Phi\hsparen[\big]{t,x,\mathfrak C\hsparen{\E\hsbrackets{X}}},
\end{equation}
let $\mathcal U$ and $\mathcal V$ be sub-sigma-algebras of $\mathcal S$,
assume that $Y_{n-1}^{\hsparen{0}}$ is
$\hsparen{\mathcal B\hsparen{\hsbrackets{0,T}\times\R^d}\otimes\mathcal U}$-measurable,
let $\psi_n\colon\hsbrackets{0,T}\times\R^d\times\Omega\to\R$ be
$\hsparen{\mathcal B\hsparen{\hsbrackets{0,T}\times\R^d}\otimes\sigma\hsparen{\mathcal U\cup\mathcal V}}$-measurable,
assume for all $t\in\hsbrackets{0,T}$, $x\in\R^d$ that
\begin{equation}\llabel{terminal-observation}
 \psi_n\hsparen{t,x}=\phi_n^{t,x}\hsparen{Y_{n-1}^{\hsparen{0}}\hsparen{t,x}},
\end{equation}
let $\beta\colon\Omega\to\hsparen{0,1}$ be a \RV\ with
$\beta_*\hsparen{\Prob}=\operatorname{Beta}\hsparen{1/2,1/2}$,
let $\lambda\colon\Omega\to\R^d$ be a standard normal \RV,
assume that $\beta$ and $\lambda$ are independent,
assume that $\sigma\hsparen{\beta,\lambda}$, $\mathcal U$, and $\mathcal V$ are independent,
let $\mathcal X\colon\hsbrackets{0,T}\times\R^d\times\Omega\to\R^d$ satisfy for all
$t\in\hsbrackets{0,T}$, $x\in\R^d$ that
\begin{equation}\llabel{time-space-sampling}
 \mathcal X\hsparen{t,x}
 =x+\hsbrackets{2t\hsparen{1-\beta}}^{1/2}\lambda,
\end{equation}
let $J_n\colon\hsbrackets{0,T}\times\R^d\times\Omega\to\R$ satisfy for all
$x\in\R^d$ that $J_n\hsparen{0,x}=0$,
assume for all $t\in\hsopenclosed{0,T}$, $x\in\R^d$
with $\hsparen{n>1}\lor\hsparen{\zeta=0}$ that
\begin{equation}\llabel{eq:rec:terminal-source}
 J_n\hsparen{t,x}
 =\pi t\hsbrackets{\beta\hsparen{1-\beta}}^{1/2}
 \psi_n\hsparen{t\beta,\mathcal X\hsparen{t,x}},
\end{equation}
and assume for all $t\in\hsbrackets{0,T}$, $x\in\R^d$ with $n=1$ and $\zeta=1$ that
\begin{equation}\llabel{eq:rec:direct-terminal-first}
 J_n\hsparen{t,x}=t\mathbb U\ifnocf.
\end{equation}
\cfload[.]
Then
\begin{enumerate}[label=(\roman*)]
\item\llabel{mean} it holds for all $t\in\hsbrackets{0,T}$, $x\in\R^d$ that
$\E\hsbrackets{J_n\hsparen{t,x}}=v_n\hsparen{t,x}-\hsparen{\heatP_t\varphi}\hsparen{x}$ and
\item\llabel{moment} it holds for all $t\in\hsbrackets{0,T}$ that
$\sup_{x\in\R^d}\LpNorm{J_n\hsparen{t,x}}_{L^{2-\theta}\hsparen{\Prob;\R}}
\le\frac{\pi t \rho}2$.
\end{enumerate}
\cfout
\end{athm}
\begin{aproof}
\argument{
 \cref{thm:rec:compatibility}
 (applied for every $s\in\hsbrackets{0,T}$, $x\in\R^d$ with
 $j\curvearrowleft n-1$, $\vartheta\curvearrowleft\hsparen{0}$,
 $t\curvearrowleft s$, $x\curvearrowleft x$, $y\curvearrowleft0$
 in the notation of \cref{thm:rec:compatibility});
 \lref{state-moment-assumptions};
}{that for all $s\in\hsbrackets{0,T}$, $x\in\R^d$ it holds that
\begin{equation}\llabel{state-means}
 \E\hsbrackets{Y_{n-1}^{\hsparen{0}}\hsparen{s,x}}=z_{n-1}\hsparen{s,x}\dott
\end{equation}}
\argument{
 \cref{set:rec:data.eq:rec:picard};
 \cref{lem:rec:deterministic.eq:rec:region};
 the assumption that $R>\hsbrackets{\hsparen{G_0+TB}^2+
 \hsparen{G_1+2B\pi^{-1/2}\sqrt T}^2}^{1/2}$;
 the assumption that for all $w\in\R^{d+1}$ with $\hsabs{w}\le R$ it holds that
 $\mathfrak C\hsparen{w}=w$;
}{that for all $s\in\hsbrackets{0,T}$, $x\in\R^d$ it holds that
\begin{equation}\llabel{clamp-inactive}
 \mathfrak C\hsparen{z_{n-1}\hsparen{s,x}}=z_{n-1}\hsparen{s,x}\dott
\end{equation}}
\argument{
 \lref{state-moment-assumptions};
 \lref{eq:rec:terminal-interface};
 \lref{terminal-observation};
 \lref{state-means};
 \lref{clamp-inactive};
 the assumption that $Y_{n-1}^{\hsparen{0}}$ is
 $\hsparen{\mathcal B\hsparen{\hsbrackets{0,T}\times\R^d}\otimes\mathcal U}$-measurable;
}{that for all $s\in\hsbrackets{0,T}$, $x\in\R^d$ it holds that
\begin{equation}\llabel{deterministic-terminal-interface}
 \E\hsbrackets{\psi_n\hsparen{s,x}}
 =\Phi\hsparen{s,x,z_{n-1}\hsparen{s,x}}
 \qquad\text{and}\qquad
 \LpNorm{\psi_n\hsparen{s,x}}_{L^{2-\theta}\hsparen{\Prob;\R}}\le \rho\dott
\end{equation}}
\argument{
 \lref{time-space-sampling};
 \lref{deterministic-terminal-interface};
 the assumption that $\psi_n$ is
 $\hsparen{\mathcal B\hsparen{\hsbrackets{0,T}\times\R^d}\otimes\sigma\hsparen{\mathcal U\cup\mathcal V}}$-measurable;
 the assumption that $\sigma\hsparen{\beta,\lambda}$, $\mathcal U$, and $\mathcal V$ are independent;
 Dynkin's $\pi$-$\lambda$ theorem;
 Fubini's theorem;
}{that for all $t\in\hsopenclosed{0,T}$, $x\in\R^d$ it holds that
\begin{equation}\llabel{conditional-terminal-interface}
 \Prob\hsparen[\big]{\E\hsbrackets[\Big]{\psi_n\hsparen{t\beta,\mathcal X\hsparen{t,x}}
 \mid t\beta,\mathcal X\hsparen{t,x}}
 =\Phi\hsparen[\big]{t\beta,\mathcal X\hsparen{t,x},
 z_{n-1}\hsparen{t\beta,\mathcal X\hsparen{t,x}}}
 }=1
\end{equation}
and
\begin{equation}\llabel{conditional-terminal-moment}
 \Prob\hsparen[\big]{
 \E\hsbrackets[\big]{\hsabs{\psi_n\hsparen{t\beta,\mathcal X\hsparen{t,x}}}^{2-\theta}
 \mid t\beta,\mathcal X\hsparen{t,x}}
 \le\rho^{2-\theta}}=1\dott
\end{equation}}
\argument{
 \lref{conditional-terminal-moment};
 the tower property of conditional expectation;
}{that for all $t\in\hsopenclosed{0,T}$, $x\in\R^d$ it holds that
\begin{equation}\llabel{random-terminal-moment}
 \LpNorm{\psi_n\hsparen{t\beta,\mathcal X\hsparen{t,x}}}_{L^{2-\theta}\hsparen{\Prob;\R}}
 \le \rho\dott
\end{equation}}
\argument{
 the assumption that $\beta_*\hsparen{\Prob}=\operatorname{Beta}\hsparen{1/2,1/2}$;
}{that for all $t\in\hsopenclosed{0,T}$, $E\in\mathcal B\hsparen{\hsparen{0,t}}$ it holds that
\begin{equation}\llabel{terminal-time-law}
 \Prob\hsparen{t\beta\in E}
 =\int_E\frac{1}{\pi\hsbrackets{s\hsparen{t-s}}^{1/2}}\dd s\dott
\end{equation}}
\argument{
 \cref{set:rec:data.eq:rec:data-smoothness};
 \cref{set:rec:data.eq:rec:picard};
 \lref{eq:rec:terminal-source};
 \lref{deterministic-terminal-interface};
 \lref{conditional-terminal-interface};
 \lref{random-terminal-moment};
 \lref{terminal-time-law};
 \cref{lem:analytic:heat-h.gaussian} in \cref{lem:analytic:heat-h}
 (applied for every $s\in\hsparen{0,T}$, $r\in\hsopenclosed{0,T}$ with
 $h\curvearrowleft\hsparen{\R^d\ni y\mapsto\Phi\hsparen{s,y,z_{n-1}\hsparen{s,y}}\in\R}$,
 $t\curvearrowleft r$, $G\curvearrowleft\lambda$
 in the notation of \cref{lem:analytic:heat-h});
 the assumption that $\lambda$ is a standard normal \RV;
 the assumption that $\beta$ and $\lambda$ are independent;
 the assumption that $\Phi\in C\hsparen{\hsbrackets{0,T}\times\R^d\times\R^{d+1},\R}$;
 the assumption that $\psi_n$ is
 $\hsparen{\mathcal B\hsparen{\hsbrackets{0,T}\times\R^d}\otimes\sigma\hsparen{\mathcal U\cup\mathcal V}}$-measurable;
 Fubini's theorem;
 the tower property of conditional expectation;
}{that for all $t\in\hsopenclosed{0,T}$, $x\in\R^d$
with $\hsparen{n>1}\lor\hsparen{\zeta=0}$ it holds that
\begin{equation}\llabel{eq:generic-mean}
\begin{aligned}
 \E\hsbrackets{J_n\hsparen{t,x}}
 &=\int_0^t\hsparen[\big]{\heatP_{t-s}
 \Phi\hsparen{s,\cdot,z_{n-1}\hsparen{s,\cdot}}}\hsparen{x}\dd s=v_n\hsparen{t,x}-\hsparen{\heatP_t\varphi}\hsparen{x}\dott
\end{aligned}
\end{equation}}
\argument{
 the assumption that for all $\omega\in\Omega$ it holds that
 $\beta\hsparen{\omega}\in\hsparen{0,1}$;
}{that for all $\omega\in\Omega$ it holds that
\begin{equation}\llabel{terminal-weight-bound}
 0\le\beta\hsparen{\omega}\hsparen{1-\beta\hsparen{\omega}}
 \le\frac14\dott
\end{equation}}
\argument{
 \lref{eq:rec:terminal-source};
 \lref{random-terminal-moment};
 \lref{terminal-weight-bound};
}{that for all $t\in\hsopenclosed{0,T}$, $x\in\R^d$
with $\hsparen{n>1}\lor\hsparen{\zeta=0}$ it holds that
\begin{equation}\llabel{generic-source-moment}
 \LpNorm{J_n\hsparen{t,x}}_{L^{2-\theta}\hsparen{\Prob;\R}}
 \le\frac{\pi t}{2}
 \LpNorm{\psi_n\hsparen{t\beta,\mathcal X\hsparen{t,x}}}_{L^{2-\theta}\hsparen{\Prob;\R}}
 \le\frac{\pi t\rho}2\dott
\end{equation}}
\argument{
 \cref{set:rec:data.eq:rec:picard};
 \cref{set:rec:modules.eq:rec:first-source-interface};
 \lref{autonomous-data};
 the assumption that $\theta\in\hsparen{0,1}$;
 the fact that for all $r\in\hsbrackets{0,T}$, $x\in\R^d$, $c\in\R$ it holds that
 $\hsparen{\heatP_r\hsparen{\R^d\ni y\mapsto c\in\R}}\hsparen{x}=c$;
 H\"older's inequality;
}{that for all $t\in\hsbrackets{0,T}$, $x\in\R^d$ with $\zeta=1$ it holds that
$\E\hsbrackets{t\mathbb U}=t\Phi\hsparen{0,0,0}
=v_1\hsparen{t,x}-\hsparen{\heatP_t\varphi}\hsparen{x}$ and
\begin{equation}\llabel{direct-source-moment}
 \LpNorm{t\mathbb U}_{L^{2-\theta}\hsparen{\Prob;\R}}
 \le t\LpNorm{\mathbb U}_{L^2\hsparen{\Prob;\R}}
 \le tA_3\le t\rho\le\frac{\pi t\rho}2\dott
\end{equation}}
\argument{
 \cref{set:rec:data.eq:rec:picard};
 the assumption that for all $x\in\R^d$ it holds that $J_n\hsparen{0,x}=0$;
 the fact that $\heatP_0\varphi=\varphi$;
}{that for all $x\in\R^d$ it holds that
\begin{equation}\llabel{zero-time}
 \E\hsbrackets{J_n\hsparen{0,x}}=v_n\hsparen{0,x}-\varphi\hsparen{x}=0
 \qquad\text{and}\qquad
 \LpNorm{J_n\hsparen{0,x}}_{L^{2-\theta}\hsparen{\Prob;\R}}=0\dott
\end{equation}}
\argument{
 \lref{eq:rec:direct-terminal-first};
 \lref{eq:generic-mean};
 \lref{generic-source-moment};
 \lref{direct-source-moment};
 \lref{zero-time};
 the assumption that $n\in\N$;
 the assumption that $\zeta\in\hsset{0,1}$;
}{\lref{mean,moment}\dott}
\end{aproof}

\begin{athm}{proposition}{prop:rec:branching}
Assume \cref{set:sample:levels}, let $\mathcal R\in\N$, $\mathfrak{C}\in\hsclosedopen{1,\infty}$,
$b\in\hsset{0,1}$, assume $q<1/2$,
for every $\ell\in\N_0$ let $A_\ell,B_\ell\in\N$ satisfy
\begin{equation}\llabel{replica-counts}
 \hsparen{A_\ell,B_\ell}=
 \begin{cases}
 \hsparen{2^\ell+\mathbf1_{\N}\hsparen{\ell}2^{\ell-1}}\hsparen{1,1}&\colon b=0,\\
 \hsparen{2^\ell,1+2\ell}&\colon b=1,
 \end{cases}
\end{equation}
let $\mathsf N\colon\Omega\to\N_0$ and $\mathsf W\colon\Omega\to\hsclosedopen{0,\infty}$ be measurable,
and assume
\begin{equation}\llabel{local-allowances}
 \mathsf N\le1+\sum_{i=1}^{\mathcal R}A_{\mathcal J_i}
 \qquad\text{and}\qquad
 \mathsf W\le \mathfrak{C}\hsbrackets[\bigg]{32+\sum_{i=1}^{\mathcal R}
  \hsparen{32\hsparen{\mathcal J_i+1}+8A_{\mathcal J_i}+8B_{\mathcal J_i}}}\ifnocf.
\end{equation}
\cfload[.]
Then
\begin{equation}\llabel{local-work}
 \max\hsset[\bigg]{\E\hsbrackets{\mathsf N},\frac{\E\hsbrackets{\mathsf W}}{\mathfrak{C}}}
 \le64\hsparen[\bigg]{1+\frac{\mathcal R\hsparen{1-q}}{1-2q}}\ifnocf.
\end{equation}
\cfout[.]
\end{athm}
\begin{aproof}
\argument{
 the assumption that for all $i\in\hsset{1,2,\ldots,\mathcal R}$, $\ell\in\N_0$
 it holds that $\Prob\hsparen{\mathcal J_i=\ell}=\hsparen{1-q}q^\ell$;
 the assumption that $0<q<1/2$;
}{that for all $i\in\hsset{1,2,\ldots,\mathcal R}$ it holds that
\begin{equation}\llabel{geometric-work}
 \E\hsbrackets{2^{\mathcal J_i}}
 =\hsparen{1-q}\sum_{\ell=0}^\infty\hsparen{2q}^\ell
 =\frac{1-q}{1-2q}\dott
\end{equation}}
\argument{
 \lref{replica-counts};
 \lref{local-allowances};
 \lref{geometric-work};
 the fact that for all $\ell\in\N_0$ it holds that
 $\ell+1\le2^\ell$ and $1+2\ell\le2^{\ell+1}$;
}{that $\E\hsbrackets{\mathsf N}\le1+2\mathcal R\hsparen{1-q}/\hsparen{1-2q}$ and
\begin{equation}\llabel{replica-budget}
 \frac{\E\hsbrackets{\mathsf W}}{\mathfrak{C}}
 \le32+\frac{64\mathcal R\hsparen{1-q}}{1-2q}\dott
\end{equation}}
\argument{
 \lref{replica-budget};
 the assumption that $0<q<1/2$;
}{\lref{local-work}\dott}
\end{aproof}

\endgroup

\section{Compatible coefficients from value evaluations}
\label{sec:oracles}

In this section we construct unbiased estimators for the gradient lift of the regularized initial~value~$\varphi$ and for the coefficient $H$ (cf.\ \cref{prop:oracle:observations.regularizations,prop:oracle:observations.eq:oracle:coefficient-map} below).
In \cref{prop:oracle:observations} below we show that $O(d)$ evaluations of the initial value $g$ and of the nonlinearity $f$ suffice to obtain estimators whose second moments are bounded independently of $d$.

\begingroup
\csname @cref@compressfalse\endcsname
\renewcommand{\creflastconjunction}{, and~}

\begin{athm}{setting}{set:oracle:modulus}
Assume \cref{set:cost:work}, let $T\in\hsparen{0,\infty}$, $\mathfrak{C}_1,\mathfrak{C}_2,\mathfrak{C}_3,\mathfrak{C}_4\in\R$,
for every $R\in\hsclosedopen{1,\infty}$ let $K_R\in\R$,
for every $d\in\N$ let $F_d\in C^1\hsparen{\R^{d+1},\R}$,
$g_d\in C\hsparen{\R^d,\R}$ satisfy for all
$v,w\in\R^{d+1}$, $x,y\in\R^d$ that
$\hsabs{F_d\hsparen{0}}\le\mathfrak{C}_1$, $\hsabs{g_d\hsparen{x}}\le \mathfrak{C}_3$,
$\hsabs{g_d\hsparen{x}-g_d\hsparen{y}}\le \mathfrak{C}_4\hsabs{x-y}$, and
\begin{equation}\llabel{eq:oracle:data}
 \hsabs{F_d\hsparen{v}-F_d\hsparen{w}}\le \mathfrak{C}_2\hsabs{v-w},
\end{equation}
for every $d\in\N$ let $\mathsf{query}_d\in\mathsf{Procedure}$,
$\mathsf{index}_d\in\mathsf{Oracle}_{\mathsf{query}_d}$ satisfy
\begin{equation}\llabel{value-query-data}
 \begin{gathered}
 \mathsf{Seed}_{\mathsf{query}_d}=\hsset{\varnothing},\qquad
 \mathsf{arity}_{\hsparen{\mathsf{query}_d,\mathsf{index}_d}}=d+1,\qquad
 \mathsf{width}_{\hsparen{\mathsf{query}_d,\mathsf{index}_d}}=1,\\
 \text{and}\qquad
 \mathsf{domain}_{\hsparen{\mathsf{query}_d,\mathsf{index}_d}}=\R^{d+1},
 \end{gathered}
\end{equation}
and assume for all $x\in\R^{d+1}$ that
\begin{equation}\llabel{value-query}
 \coord{\mathsf{value}_{\hsparen{\mathsf{query}_d,\mathsf{index}_d}}\hsparen{\varnothing,x}}{1}=F_d\hsparen{x}
 \qquad\text{and}\qquad
 \mathsf{tariff}_{\hsparen{\mathsf{query}_d,\mathsf{index}_d}}\hsparen{\varnothing,x}=1,
\end{equation}
and assume for all $d\in\N$, $R\in\hsclosedopen{1,\infty}$, $x,y\in\R^{d+1}$
with $\max\hsset{\hsabs{x},\hsabs{y}}\le R$ that
\begin{equation}\llabel{eq:oracle:modulus}
 \hsabs{\hsparen{\grad{F_d}}\hsparen{x}-\hsparen{\grad{F_d}}\hsparen{y}}
 \le K_R\hsabs{x-y}\ifnocf.
\end{equation}
\cfload[.]
\end{athm}

\begin{athm}{definition}{def:analytic:clipping}
\cfconsiderloaded{def:analytic:clipping}%
Let $a,b\in\R$.
Then we denote by $\clip_{a,b}\colon\R\to\R$ the function which satisfies for all $v\in\R$ that
$\clip_{a,b}\hsparen{v}=\max\hsset{a,\min\hsset{b,v}}$ \cfout.
\end{athm}

\begin{athm}{lemma}{lem:oracle:cutoff}
Assume \cref{set:oracle:modulus}, let $R\in\R$ satisfy
$R=1+e^{\mathfrak{C}_2T}\hsparen{\mathfrak{C}_3+T\mathfrak{C}_1+\mathfrak{C}_4}$,
let $a\colon\R\to\R$ and $\chi\colon\R\to\R$ satisfy for all $q\in\R$ that
\begin{equation}\llabel{eq:cutoff-parameters}
 a\hsparen{q}=\clip_{0,1}\hsparen[\bigg]{\frac{q-R^2}{3R^2}}
 \qquad\text{and}\qquad
 \chi\hsparen{q}=1-10\hsparen{a\hsparen{q}}^3
 +15\hsparen{a\hsparen{q}}^4-6\hsparen{a\hsparen{q}}^5,
\end{equation}
and for every $d\in\N$ let $f_d\colon\R^{d+1}\to\R$ satisfy for all $z\in\R^{d+1}$ that
$f_d\hsparen{z}=\chi\hsparen{\hsabs{z}^2}F_d\hsparen{z}$
and let $u_d=\hsparen{u_d\hsparen{t,x}}_{\hsparen{t,x}\in\hsbrackets{0,T}\times\R^d}
\colon\hsbrackets{0,T}\times\R^d\to\R$ be a \mildsolution\ solution of $\hsparen{F_d,g_d}$ \cfload.
Then there exists $\mathfrak K\in\hsclosedopen{0,\infty}$ such that
\begin{enumerate}[label=(\roman*)]
\item\llabel{regularity} it holds for all $d\in\N$ that $f_d\in C^1\hsparen{\R^{d+1},\R}$,
\item\llabel{bounds} it holds for all $d\in\N$ that
$\supnorm{f_d}_\infty\le\mathfrak{C}_1+2R\mathfrak{C}_2$ and
$\lipconstant\hsparen{f_d}\le6\mathfrak{C}_2+\frac{5\mathfrak{C}_1}{2R}$,
\item\llabel{agreement} it holds for all $d\in\N$, $x\in\R^{d+1}$ with $\hsabs{x}\le R$ that $f_d\hsparen{x}=F_d\hsparen{x}$,
\item\llabel{support} it holds for all $d\in\N$, $x\in\R^{d+1}$ with $\hsabs{x}\ge2R$ that $f_d\hsparen{x}=0$,
\item\llabel{modulus} it holds for all $d\in\N$, $x,y\in\R^{d+1}$ that
$\hsabs{\hsparen{\grad{f_d}}\hsparen{x}-\hsparen{\grad{f_d}}\hsparen{y}}\le\mathfrak K\hsabs{x-y}$, and
\item\llabel{solution} it holds for all $d\in\N$ that $u_d$ is a \mildsolution\ solution of $\hsparen{f_d,g_d}$.
\end{enumerate}
\cfout
\end{athm}
\begin{aproof}
Throughout this proof let $\mathfrak K\in\R$ satisfy
$\mathfrak K=K_{2R+1}+\frac{5\mathfrak{C}_2}{R}+\frac{32\hsparen{\mathfrak{C}_1+\hsparen{2R+1}\mathfrak{C}_2}}{R^2}$
and for every $d\in\N$ let $\eta_d\colon\R^{d+1}\to\R$ satisfy for all $z\in\R^{d+1}$ that
$\eta_d\hsparen{z}=\chi\hsparen{\hsabs{z}^2}$ \cfload.
\startnewargseq
\argument{
 \cref{set:oracle:modulus.eq:oracle:data};
 \cref{set:oracle:modulus.eq:oracle:modulus};
 the assumption that for all $d\in\N$ it holds that $F_d\in C^1\hsparen{\R^{d+1},\R}$;
}{that $\min\hsset{\mathfrak{C}_1,\mathfrak{C}_2,\mathfrak{C}_3,\mathfrak{C}_4,\mathfrak K}\ge0$, that $R\ge1$,
and that for all $d\in\N$, $z\in\R^{d+1}$ it holds that
\begin{equation}\llabel{nonlinearity-bounds}
 \hsabs{F_d\hsparen{z}}\le\mathfrak{C}_1+\mathfrak{C}_2\hsabs{z}
 \qquad\text{and}\qquad
 \hsabs{\hsparen{\grad{F_d}}\hsparen{z}}\le \mathfrak{C}_2\dott
\end{equation}}
\argument{
 \lref{eq:cutoff-parameters};
 the chain rule;
}{that for all $d\in\N$ it holds that
\begin{equation}\llabel{cutoff-derivatives}
 \eta_d\in C^2\hsparen{\R^{d+1},\R},\quad
 \supnorm{\eta_d}_\infty\le1,\quad
 \supnorm{\grad{\eta_d}}_\infty\le\frac{5}{2R},
 \quad\text{and}\quad
 \sup_{z\in\R^{d+1}}\operatornorm{\hsparen{\Hess{\eta_d}}\hsparen{z}}_{\op}
 \le\frac{32}{R^2}\dott
\end{equation}}
\argument{
 \lref{eq:cutoff-parameters};
 \lref{nonlinearity-bounds}; \lref{cutoff-derivatives};
 the assumption that for all $d\in\N$ it holds that $F_d\in C^1\hsparen{\R^{d+1},\R}$;
 the product rule;
}{\lref{regularity,bounds,agreement,support}\dott}
\startnewargseq
\argument{
 \cref{set:oracle:modulus.eq:oracle:modulus};
 \lref{nonlinearity-bounds}; \lref{cutoff-derivatives};
 \cref{lem:oracle:cutoff.regularity,lem:oracle:cutoff.support} in \cref{lem:oracle:cutoff};
 the product rule;
 the fundamental theorem of calculus;
}{\lref{modulus}\dott}
\startnewargseq
\argument{
 \cref{set:oracle:modulus.eq:oracle:data};
 \cref{prop:analytic:solution-h} (applied for every $d\in\N$ with
 $d\curvearrowleft d$, $T\curvearrowleft T$, $L_1\curvearrowleft\mathfrak{C}_1$,
 $L_2\curvearrowleft \mathfrak{C}_2$, $L_3\curvearrowleft0$, $L_4\curvearrowleft \mathfrak{C}_3$,
 $L_5\curvearrowleft \mathfrak{C}_4$, $F\curvearrowleft F_d$, $g\curvearrowleft g_d$
 in the notation of \cref{prop:analytic:solution-h});
 the assumption that for all $d\in\N$ it holds that $u_d$ is a \mildsolution\ solution of $\hsparen{F_d,g_d}$;
}{that for all $d\in\N$, $t\in\hsopenclosed{0,T}$, $x\in\R^d$ it holds that
\begin{equation}\llabel{attained-radius}
 \hsabs{\hsparen{u_d\hsparen{t,x},\hsparen{\grad[x]{u_d}}\hsparen{t,x}}}
 \le e^{\mathfrak{C}_2T}\hsparen{\mathfrak{C}_3+T\mathfrak{C}_1+\mathfrak{C}_4}=R-1\dott
\end{equation}}
\argument{
 \lref{attained-radius};
 the assumption that for all $d\in\N$ it holds that $u_d$ is a \mildsolution\ solution of $\hsparen{F_d,g_d}$;\cref{lem:oracle:cutoff.agreement} in \cref{lem:oracle:cutoff};
}{\lref{solution}\dott}
\end{aproof}

\begin{athm}{lemma}{lem:oracle:nonexpansive}
Let $m\in\N$, $R\in\hsparen{0,\infty}$ and let $v\colon\R^m\to\R$ and
$\varphi\colon\R^m\to\R^m$ satisfy for all $z\in\R^m$ that
\begin{equation}\llabel{eq:oracle:nonexpansive-map}
 v\hsparen{z}=\frac{\max\hsset{0,\hsabs{z}^2-R^2}}{2R^2}
 \qquad\text{and}\qquad
 \varphi\hsparen{z}=\frac{z}{1+\hsparen{v\hsparen{z}}^2}\ifnocf.
\end{equation}
\cfload[.]
Then
\begin{enumerate}[label=(\roman*)]
\item\llabel{regularity} it holds that $\varphi\in C^1\hsparen{\R^m,\R^m}$,
\item\llabel{identity} it holds for all $z\in\R^m$ with $\hsabs{z}\le R$ that $\varphi\hsparen{z}=z$, and
\item\llabel{bounds} it holds that
\begin{equation}\llabel{eq:bounds}
 \lipconstant\hsparen{\varphi}\le1,\qquad
 \sup_{z\in\R^m}\hsabs{\varphi\hsparen{z}}\le\hsparen[\bigg]{\frac{27}{20}}^{1/2}R<\frac{7R}{6},
 \qquad\text{and}\qquad \lipconstant\hsparen{\varphi'}\le\frac{26}{R}.
\end{equation}
\end{enumerate}
\cfout
\end{athm}
\begin{aproof}
Throughout this proof let $I_m\in\R^{m\times m}$ satisfy for all $x\in\R^m$ that $I_mx=x$
and let $h\colon\hsclosedopen{0,\infty}\to\R$,
$\alpha\colon\hsclosedopen{0,\infty}\to\R$, and $\lambda\colon\hsclosedopen{0,\infty}\to\R$
satisfy for all $s\in\hsclosedopen{0,\infty}$ that
\begin{equation}\llabel{eq:radial-parameters}
 h\hsparen{s}=\frac{4}{4+\hsparen{\max\hsset{0,s-1}}^2},\qquad
 \alpha\hsparen{s}=\frac{1}{1+s^2},
 \qquad\text{and}\qquad
 \lambda\hsparen{s}=\frac{1-2s-3s^2}{\hsparen{1+s^2}^2}\ifnocf.
\end{equation}
\cfload[.]
\startnewargseq
\argument{
 \lref{eq:oracle:nonexpansive-map}; \lref{eq:radial-parameters};
 the chain rule;
 the fact that $h'\hsparen{1}=0$;
}{\lref{regularity,identity}\dott}
\startnewargseq
\argument{
 \lref{eq:oracle:nonexpansive-map}; \lref{eq:radial-parameters};
 the chain rule;
}{that for all $z\in\R^m$ with $\hsabs{z}>R$ it holds that
\begin{equation}\llabel{radial-derivative}
 \varphi'\hsparen{z}
 =\alpha\hsparen{v\hsparen{z}}I_m
 +\frac{\lambda\hsparen{v\hsparen{z}}-\alpha\hsparen{v\hsparen{z}}}{\hsabs{z}^2}zz^{\mathsf T}\dott
\end{equation}}
\argument{
 \lref{eq:radial-parameters}; \lref{radial-derivative};
 \cref{lem:oracle:nonexpansive.regularity,lem:oracle:nonexpansive.identity} in \cref{lem:oracle:nonexpansive};
 the fundamental theorem of calculus;
}{that
\begin{equation}\llabel{nonexpansiveness}
 \lipconstant\hsparen{\varphi}\le1\dott
\end{equation}}
\argument{
 \lref{eq:oracle:nonexpansive-map};
 the fact that $\max_{s\in\hsclosedopen{0,\infty}}\frac{1+2s}{\hsparen{1+s^2}^2}=\frac{27}{20}$;
}{that
\begin{equation}\llabel{image-bound}
 \sup_{z\in\R^m}\hsabs{\varphi\hsparen{z}}\le\hsparen[\bigg]{\frac{27}{20}}^{1/2}R<\frac{7R}{6}\dott
\end{equation}}
\argument{
 \lref{eq:radial-parameters};
 the chain rule;
}{that for all $s\in\hsparen{0,\infty}$ it holds that
\begin{equation}\llabel{scalar-derivatives}
 h'\hsparen{1+2s}=\frac{-s}{\hsparen{1+s^2}^2}
 \qquad\text{and}\qquad
 h''\hsparen{1+2s}=\frac{3s^2-1}{2\hsparen{1+s^2}^3}\dott
\end{equation}}
\argument{
 \lref{eq:oracle:nonexpansive-map}; \lref{scalar-derivatives};
 the chain rule;
}{that for all $x,y,z\in\R^m$ with $\hsabs{z}>R$ it holds that
\begin{equation}\llabel{eq:second-derivative}
 \hsabs{\varphi''\hsparen{z}\hsparen{x,y}}
 \le\frac{15\sqrt2}{R}\hsabs{x}\hsabs{y}
 \le\frac{26}{R}\hsabs{x}\hsabs{y}\dott
\end{equation}}
\argument{
 \lref{nonexpansiveness}; \lref{image-bound}; \lref{eq:second-derivative};
 \cref{lem:oracle:nonexpansive.regularity,lem:oracle:nonexpansive.identity} in \cref{lem:oracle:nonexpansive};
 the fundamental theorem of calculus;
}{\lref{bounds}\dott}
\end{aproof}

\begin{athm}{corollary}{cor:oracle:nonexpansive-extension}
Assume \cref{set:oracle:modulus}, let $R,\mathfrak K\in\R$ satisfy
$R=1+e^{\mathfrak{C}_2T}\hsparen{\mathfrak{C}_3+T\mathfrak{C}_1+\mathfrak{C}_4}$
and $\mathfrak K=K_{2R+1}+\frac{26\mathfrak{C}_2}{R}$, and for every $d\in\N$
let $\varphi_d\colon\R^{d+1}\to\R^{d+1}$ and $\Phi_d\colon\R^{d+1}\to\R$
satisfy for all $z\in\R^{d+1}$ that
\begin{equation}\llabel{extension}
 \varphi_d\hsparen{z}
 =\frac{4R^4z}{4R^4+\hsparen{\max\hsset{0,\hsabs{z}^2-R^2}}^2}
 \qquad\text{and}\qquad
 \Phi_d\hsparen{z}=F_d\hsparen{\varphi_d\hsparen{z}}
\end{equation}
and let $u_d=\hsparen{u_d\hsparen{t,x}}_{\hsparen{t,x}\in\hsbrackets{0,T}\times\R^d}
\colon\hsbrackets{0,T}\times\R^d\to\R$ be a \mildsolution\ solution of $\hsparen{F_d,g_d}$ \cfload.
Then
\begin{enumerate}[label=(\roman*)]
\item\llabel{regularity} it holds for all $d\in\N$ that $\Phi_d\in C^1\hsparen{\R^{d+1},\R}$,
\item\llabel{bounds} it holds for all $d\in\N$ that $\supnorm{\Phi_d}_\infty\le\mathfrak{C}_1+\frac{7R\mathfrak{C}_2}{6}$ and $\lipconstant\hsparen{\Phi_d}\le \mathfrak{C}_2$,
\item\llabel{modulus} it holds for all $d\in\N$, $x,y\in\R^{d+1}$ that
$\hsabs{\hsparen{\grad{\Phi_d}}\hsparen{x}-\hsparen{\grad{\Phi_d}}\hsparen{y}}\le\mathfrak K\hsabs{x-y}$,
\item\llabel{solution} it holds for all $d\in\N$ that $u_d$ is a \mildsolution\ solution of $\hsparen{\Phi_d,g_d}$, and
\item\llabel{work} there exists $c\in\hsparen{0,\infty}$ such that for all $d\in\N$
there exists $p_d\in\mathsf{Procedure}$ with
$\mathsf{Input}_{p_d}=\R^{d+1}$, $\mathsf{Seed}_{p_d}=\hsset{\varnothing}$, and $\mathsf{OutDim}_{p_d}=1$
such that for all $x\in\R^{d+1}$ it holds that
\begin{equation}\llabel{implementation-cost}
 \mathsf{Result}_{p_d}\hsparen{x,\varnothing}=\hsparen{\Phi_d\hsparen{x}}
 \quad\text{and}\quad
 \work\hsparen{\hsparen{-1,\hsparen{p_d,x,\varnothing}}}\le c\hsparen{d+1}+1.
\end{equation}
\end{enumerate}
\cfout
\end{athm}
\begin{aproof}
Throughout this proof for every $d\in\N$ let $\mathbf v_d\colon\R^{d+1}\to\R$
and $\mathbf b_d\colon\R^{d+1}\to\R$ satisfy for all $z\in\R^{d+1}$ that
\begin{equation}\llabel{auxiliary-maps}
 \mathbf v_d\hsparen{z}=\frac{\max\hsset{0,\hsabs{z}^2-R^2}}{2R^2}
 \qquad\text{and}\qquad
 \mathbf b_d\hsparen{z}=\frac{1}{1+\hsparen{\mathbf v_d\hsparen{z}}^2}\ifnocf.
\end{equation}
\cfload[.]
\startnewargseq
\argument{
 \cref{set:oracle:modulus.eq:oracle:data};
 \lref{extension};
 \lref{auxiliary-maps};
 \cref{lem:oracle:nonexpansive} (applied for every $d\in\N$ with
 $m\curvearrowleft d+1$, $R\curvearrowleft R$, $v\curvearrowleft\mathbf v_d$, $\varphi\curvearrowleft\varphi_d$
 in the notation of \cref{lem:oracle:nonexpansive});
 the assumption that for all $d\in\N$ it holds that $F_d\in C^1\hsparen{\R^{d+1},\R}$;
 the chain rule;
}{\lref{regularity,bounds}\dott}
\startnewargseq
\argument{
 \cref{set:oracle:modulus.eq:oracle:data};
 \cref{set:oracle:modulus.eq:oracle:modulus};
 \lref{extension};
 \lref{auxiliary-maps};
 \cref{lem:oracle:nonexpansive} (applied for every $d\in\N$ with
 $m\curvearrowleft d+1$, $R\curvearrowleft R$, $v\curvearrowleft\mathbf v_d$, $\varphi\curvearrowleft\varphi_d$
 in the notation of \cref{lem:oracle:nonexpansive});
 the assumption that for all $d\in\N$ it holds that $F_d\in C^1\hsparen{\R^{d+1},\R}$;
 the chain rule;
}{\lref{modulus}\dott}
\startnewargseq
\argument{
 \cref{set:oracle:modulus.eq:oracle:data};
 \cref{prop:analytic:solution-h} (applied for every $d\in\N$ with
 $d\curvearrowleft d$, $T\curvearrowleft T$, $L_1\curvearrowleft\mathfrak{C}_1$,
 $L_2\curvearrowleft \mathfrak{C}_2$, $L_3\curvearrowleft0$, $L_4\curvearrowleft \mathfrak{C}_3$,
 $L_5\curvearrowleft \mathfrak{C}_4$, $F\curvearrowleft F_d$, $g\curvearrowleft g_d$
 in the notation of \cref{prop:analytic:solution-h});
 the assumption that for all $d\in\N$ it holds that $u_d$ is a \mildsolution\ solution of $\hsparen{F_d,g_d}$;
}{that for all $d\in\N$, $t\in\hsopenclosed{0,T}$, $x\in\R^d$ it holds that
\begin{equation}\llabel{attained-radius}
 \hsabs{\hsparen{u_d\hsparen{t,x},\hsparen{\grad[x]{u_d}}\hsparen{t,x}}}\le R-1\dott
\end{equation}}
\argument{
 \lref{extension}; \lref{auxiliary-maps}; \lref{attained-radius};
 \cref{lem:oracle:nonexpansive} (applied for every $d\in\N$ with
 $m\curvearrowleft d+1$, $R\curvearrowleft R$, $v\curvearrowleft\mathbf v_d$, $\varphi\curvearrowleft\varphi_d$
 in the notation of \cref{lem:oracle:nonexpansive});
 the assumption that for all $d\in\N$ it holds that $u_d$ is a \mildsolution\ solution of $\hsparen{F_d,g_d}$;
}{\lref{solution}\dott}
For every $d\in\N$ let $\boldsymbol\iota_d=\hsparen{\iota_{d,1},\ldots,\iota_{d,3d+15}}
\in\hsparen{\coord{\registermodel\hsparen{\mathsf{Seed}_{\mathsf{query}_d},\mathsf{Data}_{\mathsf{query}_d},d+8,3d+15}}{1}}^{3d+15}$
satisfy for all $i\in\N\cap\hsbrackets{2,d+1}$,
$k\in\N\cap\hsbrackets{1,d+1}$ that
\begin{gather}
 \iota_{d,1}=\hsparen{0,d+2,R,2},\enspace
 \iota_{d,2}=\hsparen{0,d+3,2,3},\enspace
 \iota_{d,3}=\hsparen{0,d+4,1,4},\enspace
 \iota_{d,4}=\hsparen{4,d+2,d+2,d+2,5},\notag\\
 \iota_{d,5}=\hsparen{4,d+3,d+3,d+2,6},\quad
 \iota_{d,6}=\hsparen{4,d+5,1,1,7},\quad
 \iota_{d,2i+3}=\hsparen{4,d+6,i,i,2i+4},\notag\\
 \iota_{d,2i+4}=\hsparen{2,d+5,d+5,d+6,2i+5},\quad
 \iota_{d,2d+7}=\hsparen{3,d+6,d+5,d+2,2d+8},\notag\\
 \iota_{d,2d+8}=\hsparen{6,d+6,d+7,2d+9,2d+10},\quad
 \iota_{d,2d+9}=\hsparen{1,d+6,d+7,2d+10},\llabel{forward-code}\\
 \iota_{d,2d+10}=\hsparen{5,d+6,d+6,d+3,2d+11},\quad
 \iota_{d,2d+11}=\hsparen{4,d+6,d+6,d+6,2d+12},\notag\\
 \iota_{d,2d+12}=\hsparen{2,d+6,d+4,d+6,2d+13},\quad
 \iota_{d,2d+13}=\hsparen{5,d+8,d+4,d+6,2d+14},\notag\\
 \iota_{d,2d+13+k}=\hsparen{4,k,k,d+8,2d+14+k},\quad
 \iota_{d,3d+15}=\hsparen{7,\mathsf{index}_d,
 \hsparen{1,2,\ldots,d+1},\hsparen{d+8},0},\notag
\end{gather}
and let
\begin{equation}\llabel{raw-program}
 \mathcal T_d
 =\hsparen{\mathsf{Seed}_{\mathsf{query}_d},\mathsf{Data}_{\mathsf{query}_d},d+8,3d+15,1,\hsparen{d+8},\boldsymbol\iota_d}\ifnocf.
\end{equation}
\cfload[.]
\startnewargseq
\argument{
 \cref{set:oracle:modulus.value-query-data};
 \cref{set:oracle:modulus.value-query};
 \lref{auxiliary-maps};
 \lref{forward-code};
 \lref{raw-program};
 the fact that $R\ge1$;
 the fact that for all $d\in\N$, $x\in\R^{d+1}$ it holds that $2R^2>0$ and $1+\hsparen{\mathbf v_d\hsparen{x}}^2\ge1$;
}{that for all $d\in\N$, $x\in\R^{d+1}$ it holds that
\begin{equation}\llabel{program-halting}
 \#\registerrun\hsparen{\mathcal T_d,x\mathbin{\tupleconcat}0_{\R^7},\varnothing}=1\dott
\end{equation}}
\argument{
 the fact that for all $x\in\N_0\cap\hsbrackets{0,10}$ it holds that
 $\mathsf{charge}\hsparen{x}=\mathbf1_{\hsbrackets{3,10}}\hsparen{x}$;
 \cref{set:cost:work.input-loading};
 \cref{set:cost:work.register-transition};
 \cref{set:cost:work.finite-execution};
 \cref{set:cost:work.program-availability};
 \cref{set:cost:work.execution-graph};
 \cref{set:cost:work.work-trace};
 \cref{set:cost:work.work-sequence};
 \cref{set:cost:work.work-operation};
 \cref{set:cost:work.evaluation-work};
 \cref{set:oracle:modulus.value-query-data};
 \cref{set:oracle:modulus.value-query};
 \lref{extension};
 \lref{auxiliary-maps};
 \lref{forward-code};
 \lref{raw-program};
 \lref{program-halting};
 the fact that $R\ge1$;
 the fact that for all $d\in\N$, $x=\hsparen{x_1,\ldots,x_{d+1}}\in\R^{d+1}$ it holds that $\hsabs{x}^2=\sum_{i=1}^{d+1}\hsparen{x_i}^2$;
}{that for all $d\in\N$ there exists $\mathbf p_d\in\mathsf{Procedure}$ with
$\mathsf{Input}_{\mathbf p_d}=\R^{d+1}$, $\mathsf{Seed}_{\mathbf p_d}=\hsset{\varnothing}$, and $\mathsf{OutDim}_{\mathbf p_d}=1$
such that for all $x\in\R^{d+1}$ it holds that
\begin{equation}\llabel{evaluation-cost}
 \begin{gathered}
 \mathsf{Result}_{\mathbf p_d}\hsparen{x,\varnothing}=\hsparen{\Phi_d\hsparen{x}}\\
 \text{and}\qquad
 \work\hsparen{\hsparen{-1,\hsparen{\mathbf p_d,x,\varnothing}}}
 \le3\hsparen{d+1}+8\le7\hsparen{d+1}+1\dott
 \end{gathered}
\end{equation}}
\argument{
 \lref{evaluation-cost};
}{\lref{work}\dott}
\end{aproof}

\begin{athm}{lemma}{lem:oracle:centered-smoothing}
Let $m\in\N$, $K,\rho\in\hsclosedopen{0,\infty}$, $f\in C^1\hsparen{\R^m,\R}$ satisfy
$\lipconstant\hsparen{\grad{f}}\le K$, let $\hsparen{\Omega,\mathcal A,\Prob}$ be a probability space,
let $\xi\colon\Omega\to\R^m$ be a \RV, and assume $\E\hsbrackets{\xi}=0$ and $\E\hsbrackets{\hsabs{\xi}^2}=\rho^2$ \cfload.
Then
\begin{enumerate}[label=(\roman*)]
\item\llabel{bias} it holds for all $w\in\R^m$ that $\hsabs{\E\hsbrackets{f\hsparen{w+\xi}}-f\hsparen{w}}\le K\rho^2/2$
and
\item\llabel{lipschitz} it holds for all $L\in\hsclosedopen{0,\infty}$, $w\in\R^m$ with $\lipconstant\hsparen{f}\le L$ that
\begin{equation}\llabel{lipschitz-bias}
 \hsabs{\E\hsbrackets{f\hsparen{w+\xi}}-f\hsparen{w}}\le\min\hsset[\bigg]{\frac{K\rho^2}{2},L\rho}.
\end{equation}
\end{enumerate}
\cfout
\end{athm}
\begin{aproof}
\argument{
 Taylor's formula;
 the assumption that $\lipconstant\hsparen{\grad{f}}\le K$;
}{that for all $w,z\in\R^m$ it holds that
\begin{equation}\llabel{quadratic-remainder}
 \hsabs{f\hsparen{w+z}-f\hsparen{w}-\hsinner{\hsparen{\grad{f}}\hsparen{w},z}}
 \le\frac{K\hsabs{z}^2}{2}\dott
\end{equation}}
\argument{
 \lref{quadratic-remainder};
 the assumption that $\E\hsbrackets{\hsabs{\xi}^2}=\rho^2$;
 the Cauchy--Schwarz inequality;
}{that for all $w\in\R^m$ it holds that
\begin{equation}\llabel{integrability}
 \E\hsbrackets{\hsabs{f\hsparen{w+\xi}}}
 \le\hsabs{f\hsparen{w}}+\rho\hsabs{\hsparen{\grad{f}}\hsparen{w}}+\frac{K\rho^2}{2}<\infty\dott
\end{equation}}
\argument{
 \lref{quadratic-remainder}; \lref{integrability};
 the assumption that $\E\hsbrackets{\xi}=0$;
 the assumption that $\E\hsbrackets{\hsabs{\xi}^2}=\rho^2$;
}{\lref{bias}\dott}
\startnewargseq
\argument{
 \cref{lem:oracle:centered-smoothing.bias} in \cref{lem:oracle:centered-smoothing};
 the assumption that $\E\hsbrackets{\hsabs{\xi}^2}=\rho^2$;
 the fact that for all $L\in\hsclosedopen{0,\infty}$, $w\in\R^m$ with $\lipconstant\hsparen{f}\le L$ it holds that
 $\E\hsbrackets{\hsabs{f\hsparen{w+\xi}-f\hsparen{w}}}\le L\E\hsbrackets{\hsabs{\xi}}$;
 the Cauchy--Schwarz inequality;
}{\lref{lipschitz}\dott}
\end{aproof}

\begin{athm}{lemma}{lem:oracle:centered-radius}
Let $m\in\N$, $a,b\in\hsclosedopen{0,\infty}$, let $\hsparen{\Omega,\mathcal A,\Prob}$ be a probability space,
let $G\colon\Omega\to\R^m$ be a standard normal \RV,
let $W\colon\Omega\to\hsbrackets{-1,1}^m$ be a uniformly distributed \RV,
assume that $G$ and $W$ are independent \cfload.
Then
\begin{equation}\llabel{eq:oracle:centered-radius}
 \E\hsbrackets{aG+bW}=0
 \qquad\text{and}\qquad
 \E\hsbrackets{\hsabs{aG+bW}^2}=\frac{m\hsparen{3a^2+b^2}}{3}\ifnocf.
\end{equation}
\cfout[.]
\end{athm}
\begin{aproof}
\startnewargseq
\argument{
 the assumption that $G$ is a standard normal \RV;
 the assumption that $W$ is uniformly distributed on $\hsbrackets{-1,1}^m$;
 the assumption that $G$ and $W$ are independent;
}{that \llabel{moments}$\E\hsbrackets{G}=0$, $\E\hsbrackets{W}=0$, $\E\hsbrackets{\hsabs{G}^2}=m$,
 $\E\hsbrackets{\hsabs{W}^2}=m/3$, and $\E\hsbrackets{\hsinner{G,W}}=0$\dott}
\argument{
 \lref{moments};
}{\lref{eq:oracle:centered-radius}\dott}
\end{aproof}

\begin{athm}{lemma}{lem:oracle:curvature}
Let $d\in\N$, $L,K\in\hsclosedopen{0,\infty}$, $\delta\in\hsopenclosed{0,1}$,
$f\in C^1\hsparen{\R^d,\R}$ satisfy $\supnorm{f}_\infty<\infty$,
$\lipconstant\hsparen{f}\le L$, and $\lipconstant\hsparen{\grad{f}}\le K$,
let $\hsparen{\Omega,\mathcal A,\Prob}$ be a probability space,
let $G\colon\Omega\to\R^d$ be a standard normal \RV,
and let $\Phi=\hsparen{\Phi\hsparen{x}}_{x\in\R^d}\colon\R^d\to\R$ satisfy for all $x\in\R^d$ that
\begin{equation}\llabel{eq:oracle:primitive}
 \Phi\hsparen{x}=\E\hsbrackets{f\hsparen{x+\delta G}}\ifnocf.
\end{equation}
\cfload[.]
Then
\begin{enumerate}[label=(\roman*)]
\item\llabel{smoothness} it holds that $\Phi\in C^\infty\hsparen{\R^d,\R}$,
\item\llabel{derivatives} it holds for all $\alpha\in\hsparen{\N_0}^d$ that
$\sup_{x\in\R^d}\hsabs{\hsparen{\partial^\alpha\Phi}\hsparen{x}}<\infty$,
\item\llabel{bounds} it holds that $\supnorm{\Phi-f}_\infty\le\min\hsset{L\delta\sqrt d,Kd\delta^2/2}$ and $\supnorm{\Phi}_\infty\le\supnorm{f}_\infty$,
\item\llabel{lipschitz} it holds that $\lipconstant\hsparen{\Phi}\le L$ and $\lipconstant\hsparen{\grad{\Phi}}\le K$,
and
\item\llabel{modulus} it holds for all $x,y\in\R^d$ that $\hsabs{\hsparen{\grad{\Phi}}\hsparen{x}-\hsparen{\grad{\Phi}}\hsparen{y}}\le K\hsabs{x-y}$.
\end{enumerate}
\cfout
\end{athm}
\begin{aproof}
\argument{
 \lref{eq:oracle:primitive};
 the assumption that $G$ is a standard normal \RV;
 the assumption that $\supnorm{f}_\infty<\infty$;
 the fact that for all $\alpha\in\hsparen{\N_0}^d$ it holds that
 $\int_{\R^d}\hsabs{\partial^\alpha\hsparen{\exp\hsparen{-\hsabs{z}^2/2}}}\dd z<\infty$;
 the dominated convergence theorem;
}{\lref{smoothness,derivatives}\dott}
\startnewargseq
\argument{
 \lref{eq:oracle:primitive};
 the assumption that $\lipconstant\hsparen{f}\le L$;
 the dominated convergence theorem;
}{that for all $x\in\R^d$ it holds that
\begin{equation}\llabel{gradient-mean}
 \hsparen{\grad{\Phi}}\hsparen{x}=\E\hsbrackets{\hsparen{\grad{f}}\hsparen{x+\delta G}}\dott
\end{equation}}
\argument{
 \lref{eq:oracle:primitive}; \lref{gradient-mean};
 the assumption that $\lipconstant\hsparen{f}\le L$;
 the assumption that $\lipconstant\hsparen{\grad{f}}\le K$;
}{\lref{lipschitz,modulus}\dott}
\startnewargseq
\argument{
 \lref{eq:oracle:primitive};
 \cref{lem:oracle:centered-smoothing} (applied with $m\curvearrowleft d$, $K\curvearrowleft K$,
 $\rho\curvearrowleft\delta\sqrt d$, $f\curvearrowleft f$, $\xi\curvearrowleft\delta G$
 in the notation of \cref{lem:oracle:centered-smoothing});
 the assumption that $G$ is a standard normal \RV;
 the assumption that $\lipconstant\hsparen{f}\le L$;
}{\lref{bounds}\dott}
\end{aproof}

\begin{athm}{lemma}{lem:oracle:clamp}
Assume \cref{set:cost:work}, let $d\in\N$, $R\in\hsparen{0,\infty}$.
Then there exists $\mathfrak C\colon\R^d\to\R^d$ such that
\begin{enumerate}[label=(\roman*)]
\item\llabel{identity} it holds for all $x\in\R^d$ with $\hsabs{x}\le R$ that $\mathfrak C\hsparen{x}=x$,
\item\llabel{bounds} it holds that $\lipconstant\hsparen{\mathfrak C}\le1$ and
$\sup_{x\in\R^d}\hsabs{\mathfrak C\hsparen{x}}\le R\hsparen{343/243}^{1/2}$, and
\item\llabel{work} for every $p\in\mathsf{Procedure}$ there exists $q\in\mathsf{Procedure}$ with
$\mathsf{Input}_q=\R^d$, $\mathsf{Seed}_q=\mathsf{Seed}_p$, and $\mathsf{Dim}_q=\mathsf{OutDim}_q=d$
such that for all $j\in\N\cap\hsbrackets{1,\mathsf{Lines}_q}$, $x\in\R^d$, $\omega\in\mathsf{Seed}_p$
it holds that $\coord{\mathsf{op}_{q,j}}{1}\in\hsset{0,1,\ldots,6}$,
$\mathsf{Result}_q\hsparen{x,\omega}=\mathfrak C\hsparen{x}$, and
$\work\hsparen{\hsparen{-1,\hsparen{q,x,\omega}}}\le29d$.
\end{enumerate}
\cfout
\end{athm}
\begin{aproof}
Throughout this proof let $\rho=\hsceil{\frac{\ln\hsparen{d}}{\ln\hsparen{4}}}$,
let $\mathbf P\colon\R^d\to\hsbrackets{-R,R}^d$ satisfy for all $x=\hsparen{x_1,\ldots,x_d}\in\R^d$ that
$\mathbf P\hsparen{x}=\hsparen{\clip_{-R,R}\hsparen{x_1},\ldots,\clip_{-R,R}\hsparen{x_d}}$,
let $\mathbf a\colon\hsclosedopen{0,\infty}\to\R$ satisfy for all $x\in\hsclosedopen{0,\infty}$ that
\begin{equation}\llabel{radial-factor}
 \mathbf a\hsparen{x}=1-\frac{\textstyle\sum_{j=0}^{\rho}2^{-3j}\hsbrackets[\big]{\max\hsset{0,x-4^jR^2}-\max\hsset{0,x-4^{j+1}R^2}}}{6R^2},
\end{equation}
let $\mathbf Q\colon\R^d\to\R^d$ satisfy for all $x\in\R^d$ that
$\mathbf Q\hsparen{x}=\mathbf a\hsparen{\hsabs{x}^2}x$,
and let $\mathfrak C\colon\R^d\to\R^d$ satisfy for all $x\in\R^d$ that
$\mathfrak C\hsparen{x}=\mathbf Q\hsparen{\mathbf P\hsparen{x}}$ \cfload.
\startnewargseq
\argument{
 the fact that for all $r,s\in\R$ it holds that
 $\hsabs{\clip_{-R,R}\hsparen{r}-\clip_{-R,R}\hsparen{s}}\le\hsabs{r-s}$;
 the fact that $d\le4^{\rho}$;
}{that for all $x,y\in\R^d$ it holds that
\begin{equation}\llabel{coordinate-bounds}
 \hsabs{\mathbf P\hsparen{x}-\mathbf P\hsparen{y}}\le\hsabs{x-y}
 \qquad\text{and}\qquad
 \hsabs{\mathbf P\hsparen{x}}^2\le dR^2\le4^{\rho}R^2\dott
\end{equation}}
\argument{
 \lref{radial-factor};
}{that for all $j\in\hsset{0,1,\ldots,\rho}$, $s\in\hsbrackets{1,4}$,
$x\in\hsbrackets{0,R^2}$, $r\in\hsclosedopen{4^{\rho+1}R^2,\infty}$ it holds that
\begin{equation}\llabel{affine-pieces}
 \mathbf a\hsparen{x}=1,
 \qquad
 \mathbf a\hsparen{r}=2^{-\rho-1},
 \qquad\text{and}\qquad
 \mathbf a\hsparen{s4^jR^2}=\frac{2^{-j}\hsparen{7-s}}{6}\dott
\end{equation}}
\argument{
 \lref{affine-pieces};
 the chain rule;
 the spectral theorem for symmetric matrices;
 the fact that for all $j\in\N_0$, $s\in\hsbrackets{1,4}$ it holds that
 $2^{-j}\max\hsset{\hsabs{7-s},\hsabs{7-3s}}\le6$;
}{that for all $j\in\hsset{0,1,\ldots,\rho}$, $s\in\hsparen{1,4}$, $x,h\in\R^d$
with $\hsabs{x}^2=s4^jR^2$ it holds that
\begin{equation}\llabel{radial-derivative}
 \begin{split}
 \hsabs{\mathbf Q'\hsparen{x}h}
 =\frac{2^{-j}}{6}\hsabs[\bigg]{\hsparen{7-s}h-\frac{2\hsinner{x,h}}{4^jR^2}x}\le\frac{2^{-j}}{6}\max\hsset{\hsabs{7-s},\hsabs{7-3s}}\hsabs{h}
 \le\hsabs{h}\dott
 \end{split}
\end{equation}}
\argument{
 \lref{coordinate-bounds};
 \lref{affine-pieces};
 \lref{radial-derivative};
 the fact that $\mathbf Q\in C\hsparen{\R^d,\R^d}$;
 the fact that for all $x,y\in\R^d$ with $x\ne y$ and all $j\in\hsset{0,1,\ldots,\rho+1}$ it holds that
 $\#\hsset{t\in\hsbrackets{0,1}\colon\hsabs{\hsparen{1-t}x+ty}^2=4^jR^2}\le2$;
 the fact that for all $r\in\hsbrackets{-R,R}$ it holds that $\clip_{-R,R}\hsparen{r}=r$;
 the fundamental theorem of calculus;
}{that $\lipconstant\hsparen{\mathfrak C}\le1$ and that for all $x\in\R^d$ with $\hsabs{x}\le R$ it holds that $\mathfrak C\hsparen{x}=x$\dott}
\startnewargseq
\argument{
 \lref{coordinate-bounds};
 \lref{affine-pieces};
 the fact that $\max_{s\in\hsbrackets{1,4}}\frac{s^{1/2}\hsparen{7-s}}{6}=\hsparen[\big]{\frac{343}{243}}^{1/2}$;
}{that
\begin{equation}\llabel{eq:image-bound}
 \sup_{x\in\R^d}\hsabs{\mathfrak C\hsparen{x}}\le R\hsparen[\bigg]{\frac{343}{243}}^{1/2}\dott
\end{equation}}
In the following let $\mathbf S=\hsparen{\mathbf S_{-1},\mathbf S_0,\ldots,\mathbf S_{\rho}}
\colon\hsclosedopen{0,\infty}\to\R^{\rho+2}$ satisfy for all $x\in\hsclosedopen{0,\infty}$,
$j\in\hsset{0,1,\ldots,\rho}$ that
\begin{equation}\llabel{sum-recursion}
 \mathbf S_{-1}\hsparen{x}=0
 \qquad\text{and}\qquad
 \mathbf S_j\hsparen{x}=\mathbf S_{j-1}\hsparen{x}
 +\frac{2^{-3j}}{6R^2}\hsbrackets[\big]{\max\hsset{0,x-4^jR^2}-\max\hsset{0,x-4^{j+1}R^2}}\ifnocf.
\end{equation}
\cfload[.]
\startnewargseq
\argument{
 \lref{radial-factor};
 \lref{sum-recursion};
}{that for all $x\in\hsclosedopen{0,\infty}$ it holds that
\begin{equation}\llabel{radial-evaluation}
 \mathbf a\hsparen{x}=1-\mathbf S_{\rho}\hsparen{x}\dott
\end{equation}}
\cfadd{def:cost:register}
In the following let $\mathbf n=6+8d+\hsparen{2d-1}+3+11\hsparen{\rho+1}+\rho+1+d$
and for every $p\in\mathsf{Procedure}$ let
\begin{equation}\llabel{positive-part-program}
 \mathcal H_p
 =\hsparen{\mathsf{Seed}_p,\mathsf{Data}_p,2,2,1,\hsparen{1},
 \hsparen{\hsparen{6,1,2,2,0},\hsparen{0,1,0,0}}}\ifnocf.
\end{equation}
\cfload[.]
\startnewargseq
\argument{
 \lref{positive-part-program};
}{that for all $p\in\mathsf{Procedure}$, $x\in\R$, $\omega\in\mathsf{Seed}_p$ it holds that
\begin{equation}\llabel{positive-part-execution}
 \begin{gathered}
 \#\registerrun\hsparen{\mathcal H_p,\hsparen{x,0},\omega}=1\\
 \text{and}\qquad
 \begin{aligned}
 &\hsset[\bigg]{\hsparen{\coord{v\hsparen{L}}{1},\sum_{\ell=0}^{L-1}\lambda\hsparen{\ell}}\colon
 \hsparen{L,\eta,v,\lambda,\tau}\in\registerrun\hsparen{\mathcal H_p,\hsparen{x,0},\omega}}=\hsset{\hsparen{\max\hsset{0,x},1}}\dott
 \end{aligned}
 \end{gathered}
\end{equation}}
\argument{
 the fact that for all $x\in\N_0\cap\hsbrackets{0,10}$ it holds that
 $\mathsf{charge}\hsparen{x}=\mathbf1_{\hsbrackets{3,10}}\hsparen{x}$;
 \lref{sum-recursion};
 \lref{radial-evaluation};
 \lref{positive-part-execution};
 the fact that for all $j\in\N_0$ it holds that $4^{j+1}R^2=4\hsparen{4^jR^2}$
 and $8\frac{2^{-3\hsparen{j+1}}}{6R^2}=\frac{2^{-3j}}{6R^2}$;
 the fact that for all $x\in\R$ it holds that
 $\clip_{-R,R}\hsparen{x}=-R+\max\hsset{0,x+R}-\max\hsset{0,x-R}$;
 the fact that for all $x=\hsparen{x_1,\ldots,x_d}\in\R^d$ it holds that $\hsabs{x}^2=\sum_{i=1}^d x_i^2$;
 the fact that $6R^2>0$;
}{that for every $p\in\mathsf{Procedure}$ there exist
$\boldsymbol\iota_p=\hsparen{\iota_{p,1},\ldots,\iota_{p,\mathbf n}}
\in\hsparen{\coord{\mathsf{Model}_{p,d+16,\mathbf n}}{1}}^{\mathbf n}$
and $\mathcal T_p$ with
\begin{equation}\llabel{clamp-program}
 \begin{gathered}
 \mathcal T_p
 =\hsparen{\mathsf{Seed}_p,\mathsf{Data}_p,d+16,\mathbf n,d,\hsparen{1,2,\ldots,d},\boldsymbol\iota_p}\quad
 \text{and}\quad
 \hsset{\coord{\iota_{p,j}}{1}\colon j\in\N\cap\hsbrackets{1,\mathbf n}}
 \subseteq\hsset{0,1,\ldots,6}
 \end{gathered}
\end{equation}
which satisfy that for all $x\in\R^d$, $\omega\in\mathsf{Seed}_p$ there exists
$\hsparen{L,\eta,v,\lambda,\tau}\in
\registerrun\hsparen{\mathcal T_p,x\mathbin{\tupleconcat}0_{\R^{16}},\omega}$ such that
\begin{equation}\llabel{clamp-execution}
 \begin{gathered}
 \registerrun\hsparen{\mathcal T_p,x\mathbin{\tupleconcat}0_{\R^{16}},\omega}
 =\hsset{\hsparen{L,\eta,v,\lambda,\tau}},\qquad
 \hsparen{\coord{v\hsparen{L}}{1},\ldots,\coord{v\hsparen{L}}{d}}=\mathfrak C\hsparen{x},\\
 \text{and}\qquad
 \sum_{\ell=0}^{L-1}\lambda\hsparen{\ell}
 =6d+\hsparen{2d-1}+3+\hsparen{2\rho+1}+7\hsparen{\rho+1}+1+d\dott
 \end{gathered}
\end{equation}}
\startnewargseq
\argument{
 \cref{set:cost:work.program-availability};
 \lref{clamp-program};
 \lref{clamp-execution};
}{that for every $p\in\mathsf{Procedure}$ there exists $\mathbf q_p\in\mathsf{Procedure}$ which satisfies that
\begin{equation}\llabel{compiled-procedure}
 \begin{gathered}
 \hsparen{\mathsf{Seed}_{\mathbf q_p},\mathsf{Oracle}_{\mathbf q_p},\mathsf{Data}_{\mathbf q_p}}
 =\hsparen{\mathsf{Seed}_p,\mathsf{Oracle}_p,\mathsf{Data}_p},\\
 \hsparen{\mathsf{Reg}_{\mathbf q_p},\mathsf{Lines}_{\mathbf q_p},\mathsf{Dim}_{\mathbf q_p},\mathsf{OutDim}_{\mathbf q_p}}
 =\hsparen{d+16,\mathbf n,d,d},\\
 \text{and}\qquad
 \hsparen{\mathsf{Code}_{\mathbf q_p},\mathsf{Return}_{\mathbf q_p},\mathsf{Input}_{\mathbf q_p}}
 =\hsparen{\boldsymbol\iota_p,\hsparen{1,2,\ldots,d},\R^d}\dott
 \end{gathered}
\end{equation}}
\startnewargseq
\argument{
 \cref{set:cost:work.input-loading};
 \cref{set:cost:work.register-transition};
 \cref{set:cost:work.step-recursion};
 \cref{set:cost:work.execution-length};
 \cref{set:cost:work.finite-execution};
 \cref{set:cost:work.work-trace};
 \cref{set:cost:work.evaluation-work};
 \lref{clamp-program};
 \lref{clamp-execution};
 \lref{compiled-procedure};
 the fact that $\rho\le d$;
}{that for all $p\in\mathsf{Procedure}$, $x\in\R^d$, $\omega\in\mathsf{Seed}_p$ it holds that
$\mathsf{Result}_{\mathbf q_p}\hsparen{x,\omega}=\mathfrak C\hsparen{x}$ and
\begin{equation}\llabel{evaluation-cost}
 \begin{aligned}
 \work\hsparen{\hsparen{-1,\hsparen{\mathbf q_p,x,\omega}}}
 &\le6d+\hsparen{2d-1}+3+\hsparen{2\rho+1}+7\hsparen{\rho+1}+1+d\\
 &=9d+9\rho+11\le29d\dott
 \end{aligned}
\end{equation}}
\argument{\lref{clamp-program}; \lref{compiled-procedure}; \lref{evaluation-cost};}{\lref{work}\dott}
\end{aproof}

\begin{athm}{lemma}{lem:oracle:symmetric}
Let $d\in\N$, $L\in\hsclosedopen{0,\infty}$, $s\in\hsparen{0,\infty}$, $w\in\R^d$,
$f\in C\hsparen{\R^d,\R}$ satisfy $\lipconstant\hsparen{f}\le L$,
let $\hsparen{\Omega,\mathcal A,\Prob}$ be a probability space,
let $G\colon\Omega\to\R^d$ be a standard normal \RV,
let $\Phi=\hsparen{\Phi\hsparen{x}}_{x\in\R^d}\colon\R^d\to\R$ satisfy for all $x\in\R^d$ that
$\Phi\hsparen{x}=\E\hsbrackets{f\hsparen{x+sG}}$,
and let $U\colon\Omega\to\R$ and $V\colon\Omega\to\R^d$ satisfy
\begin{equation}\llabel{eq:oracle:symmetric}
 U=\frac{f\hsparen{w+sG}+f\hsparen{w-sG}}{2}
 \qquad\text{and}\qquad
 V=\frac{G\hsbrackets{f\hsparen{w+sG}-f\hsparen{w-sG}}}{2s}\ifnocf.
\end{equation}
\cfload[.]
Then
\begin{enumerate}[label=(\roman*)]
\item\llabel{smoothness} it holds that $\Phi\in C^\infty\hsparen{\R^d,\R}$,
\item\llabel{means} it holds that $\E\hsbrackets{U}=\Phi\hsparen{w}$ and $\E\hsbrackets{V}=\hsparen{\grad{\Phi}}\hsparen{w}$,
\item\llabel{moment} it holds that $\E\hsbrackets{\hsabs{V}^2}\le L^2\hsparen{1+\sqrt{d+1}}^2\le2\hsparen{d+2}L^2$, and
\item\llabel{boundedness} it holds that $\hsabs{U}\le\supnorm{f}_\infty$.
\end{enumerate}
\cfout
\end{athm}
\begin{aproof}
Throughout this proof let $a\colon\R^d\to\R$ satisfy for all $z\in\R^d$ that
$a\hsparen{z}=\frac{f\hsparen{w+sz}-f\hsparen{w-sz}}{2s}$ and let
$M=\E\hsbrackets{\hsabs{G}^2\hsparen{a\hsparen{G}}^2}$ \cfload.
\startnewargseq
\argument{
 the assumption that $G$ is a standard normal \RV;
 the assumption that $\lipconstant\hsparen{f}\le L$;
 the fact that for all $x,z\in\R^d$ it holds that $\hsabs{f\hsparen{x+sz}}\le\hsabs{f\hsparen{x}}+Ls\hsabs{z}$;
 the dominated convergence theorem;
}{that $\Phi\in C^\infty\hsparen{\R^d,\R}$ and that for all $x\in\R^d$ it holds that
\begin{equation}\llabel{gradient-score}
 \hsparen{\grad{\Phi}}\hsparen{x}=\frac{\E\hsbrackets{Gf\hsparen{x+sG}}}{s}\dott
\end{equation}}
\argument{
 \lref{eq:oracle:symmetric}; \lref{gradient-score};
 the assumption that $\lipconstant\hsparen{f}\le L$;
 the fact that $G_*\hsparen{\Prob}=\hsparen{-G}_*\hsparen{\Prob}$;
}{\lref{means}\dott}
\startnewargseq
\argument{
 the assumption that $\lipconstant\hsparen{f}\le L$;
 the assumption that $G$ is a standard normal \RV;
}{that $\lipconstant\hsparen{a}\le L$, that $a\hsparen{0}=0$,
that for all $z\in\R^d$ it holds that $a\hsparen{-z}=-a\hsparen{z}$, and that
\begin{equation}\llabel{fourth-moment-bound}
 M\le L^2\E\hsbrackets{\hsabs{G}^4}=L^2d\hsparen{d+2}<\infty\dott
\end{equation}}
\argument{
 the fact that $\lipconstant\hsparen{a}\le L$;
 Rademacher's theorem;
}{that there exists a Lebesgue-measurable $\mathbf E\subseteq\R^d$ with $\int_{\mathbf E}1\dd z=0$
which satisfies that for all $z\in\R^d\backslash\mathbf E$ it holds that
$a$ is differentiable at $z$ and that
\begin{equation}\llabel{gradient-bound}
 \hsabs{\hsparen{\grad{a}}\hsparen{z}}\le L\dott
\end{equation}}
\startnewargseq
\argument{
 the fact that $\lipconstant\hsparen{a}\le L$;
 the fact that for all $z\in\R^d$ it holds that $a\hsparen{-z}=-a\hsparen{z}$;
 the assumption that $G$ is a standard normal \RV;
 the Gaussian Poincar\'e inequality;
}{that
\begin{equation}\llabel{scalar-variance}
 \E\hsbrackets{\hsparen{a\hsparen{G}}^2}\le L^2\dott
\end{equation}}
\argument{
 \lref{fourth-moment-bound}; \lref{gradient-bound}; \lref{scalar-variance};
 the assumption that $G$ is a standard normal \RV;
 Gaussian integration by parts;
 the Cauchy--Schwarz inequality;
}{that
\begin{equation}\llabel{eq:ibp}
 M=d\E\hsbrackets{\hsparen{a\hsparen{G}}^2}
 +\frac{2}{\hsparen{2\pi}^{d/2}}\int_{\R^d\backslash\mathbf E}
 a\hsparen{z}\hsinner{z,\hsparen{\grad{a}}\hsparen{z}}e^{-\hsabs{z}^2/2}\dd z
 \le dL^2+2LM^{1/2}\dott
\end{equation}}
\argument{
 \lref{eq:oracle:symmetric}; \lref{eq:ibp};
 the fact that $M\ge0$;
}{\lref{moment,boundedness}\dott}
\end{aproof}

\begin{athm}{proposition}{prop:oracle:observations}
Assume \cref{set:cost:work}, let $L_1,L_2,L_3,L_4,L_5\in\hsclosedopen{0,\infty}$,
$R,h\in\hsparen{0,\infty}$, $d\in\N$, $\delta\in\hsopenclosed{0,1}$, $\rho\in\hsset{0,1}$,
$f\in C^1\hsparen{\R^{d+1},\R}$, $g\in C\hsparen{\R^d,\R}$ satisfy
$\supnorm{f}_\infty\le L_1$, $\lipconstant\hsparen{f}\le L_2$,
$\lipconstant\hsparen{\grad{f}}\le L_3$, $\supnorm{g}_\infty\le L_4$, and $\lipconstant\hsparen{g}\le L_5$,
let $\hsparen{\Omega,\mathcal S,\Prob}$ be a probability space,
let $\xi_i\colon\Omega\to\R^d$, $i\in\N$, be \iid\ standard normal \RVs,
let $\zeta_i\colon\Omega\to\R^{d+1}$, $i\in\N$, be \iid\ standard normal \RVs,
assume that $\hsparen{\xi_1,\xi_2,\ldots}$ and $\hsparen{\zeta_1,\zeta_2,\ldots}$ are independent,
let $\mathfrak C\colon\R^{d+1}\to\R^{d+1}$ satisfy
$\lipconstant\hsparen{\mathfrak C}\le1$ and $\supnorm{\mathfrak C}_\infty\le2R$,
assume for all $w\in\R^{d+1}$ with $\hsabs{w}\le R$ that $\mathfrak C\hsparen{w}=w$,
let $\Phi=\hsparen{\Phi\hsparen{y,p}}_{\hsparen{y,p}\in\R\times\R^d}\in C^\infty\hsparen{\R^{d+1},\R}$,
$\varphi=\hsparen{\varphi\hsparen{x}}_{x\in\R^d}\in C^\infty\hsparen{\R^d,\R}$ satisfy for all $w\in\R^{d+1}$, $x\in\R^d$ that
\begin{equation}\llabel{regularizations}
 \Phi\hsparen{w}=\E\hsbrackets{f\hsparen{w+\delta\zeta_1}}
 \qquad\text{and}\qquad
 \varphi\hsparen{x}=\E\hsbrackets{g\hsparen{x+h\xi_1}},
\end{equation}
let $\phi\colon\R^{d+1}\to\R^d$, $\psi\colon\R^{d+1}\to\R^{d+1}$, and
$H\colon\R^{d+1}\to\R^d\times\R^{d+1}$ satisfy for all $w=\hsparen{w_1,w_2}\in\R\times\R^d$ that
$\phi\hsparen{w}=\hsparen{\grad[p]{\Phi}}\hsparen{w}$,
\begin{equation}\llabel{eq:oracle:coefficient-map}
 \psi\hsparen{w}=\hsparen{\Phi\hsparen{w}-\hsparen{1-\rho}\hsinner{\phi\hsparen{w},w_2},\hsparen{\partial_y\Phi}\hsparen{w}w_2},
 \quad\text{and}\quad
 H\hsparen{w}=\hsparen{\phi\hsparen{\mathfrak C\hsparen{w}},\psi\hsparen{\mathfrak C\hsparen{w}}},
\end{equation}
let $\alpha=\hsparen{\alpha_1,\ldots,\alpha_5}$, $\beta=\hsparen{\beta_1,\ldots,\beta_5}\in\N^5$ satisfy
\begin{equation}\llabel{oracle-dimensions}
 \alpha=\hsparen{1,1,d+1,d,d+1}
 \qquad\text{and}\qquad
 \beta=\hsparen{d,d+1,1,1,d+1},
\end{equation}
for every $j\in\hsset{1,2,3,4,5}$ let $U_j\subseteq\R^{\alpha_j}$ satisfy
\begin{equation}\llabel{oracle-domains}
 U_j=\hsset*{z\in\R^{\alpha_j}\colon
 \mathbf1_{\hsset{1,2}}\hsparen{j}\mathbf1_{\N}\hsparen{z}
 +\mathbf1_{\hsset{3,4,5}}\hsparen{j}=1},
\end{equation}
for every $j\in\hsset{1,2,3,4,5}$ let $\mathsf F_j\colon\Omega\times U_j\to\R^{\beta_j}$
satisfy for all $\omega\in\Omega$, $z\in U_j$, $y\in\R^{\beta_j}$ that
\begin{equation}\llabel{oracle-values}
 \begin{aligned}
 \mathbf1_{\hsset{\mathsf F_j\hsparen{\omega,z}}}\hsparen{y}
 &=\mathbf1_{\hsset{1}}\hsparen{j}
 \mathbf1_{\hsset{\hsparen{i,\xi_i\hsparen{\omega}}\colon i\in\N}}\hsparen{z,y}
 +\mathbf1_{\hsset{2}}\hsparen{j}
 \mathbf1_{\hsset{\hsparen{i,\zeta_i\hsparen{\omega}}\colon i\in\N}}\hsparen{z,y}\\
 &\quad+\mathbf1_{\hsset{3}}\hsparen{j}
 \mathbf1_{\hsset{\hsparen{w,\hsparen{f\hsparen{w}}}\colon w\in\R^{d+1}}}\hsparen{z,y}
 +\mathbf1_{\hsset{4}}\hsparen{j}
 \mathbf1_{\hsset{\hsparen{x,\hsparen{g\hsparen{x}}}\colon x\in\R^d}}\hsparen{z,y}\\
 &\quad+\mathbf1_{\hsset{5}}\hsparen{j}
 \mathbf1_{\hsset{\hsparen{w,\mathfrak C\hsparen{w}}\colon w\in\R^{d+1}}}\hsparen{z,y},
 \end{aligned}
\end{equation}
for every $\kappa\in\hsclosedopen{0,\infty}$, $j\in\hsset{1,2,3,4,5}$ let
$\mathsf u_{(\kappa,j)}\colon\Omega\times U_j\to\hsclosedopen{0,\infty}$ satisfy for all
$\omega\in\Omega$, $z\in U_j$ that
\begin{equation}\llabel{evaluation-oracles}
 \mathsf u_{(\kappa,j)}\hsparen{\omega,z}
 =d\mathbf1_{\hsset{1}}\hsparen{j}
 +\hsparen{d+1}\mathbf1_{\hsset{2}}\hsparen{j}
 +\kappa\mathbf1_{\hsset{5}}\hsparen{j},
\end{equation}
for every $\kappa\in\hsclosedopen{0,\infty}$, $k,b\in\N$ let
\begin{equation}\llabel{evaluation-programs}
 \mathbb X_{\kappa,k,b}
 =\hsset*{\mathcal T\in\programspace\hsparen{\Omega,
 \hsparen{\alpha_j,\beta_j,U_j,\mathsf F_j,\mathsf u_{(\kappa,j)}}_{j\in\hsset{1,2,3,4,5}},b}
 \colon\coord{\mathcal T}{3}\ge k},
\end{equation}
for every $\kappa\in\hsclosedopen{0,\infty}$, $k,b\in\N$, $\mathcal T\in\mathbb X_{\kappa,k,b}$ let
$\mathbf O_{\mathcal T}\colon\R^{\coord{\mathcal T}{3}}\to\R^b$
satisfy for all $z\in\R^{\coord{\mathcal T}{3}}$ that
\begin{equation}\llabel{evaluation-output}
 \mathbf O_{\mathcal T}\hsparen{z}
 =\hsparen{z_{\coord{\coord{\mathcal T}{6}}{1}},\ldots,z_{\coord{\coord{\mathcal T}{6}}{b}}},
\end{equation}
for every $\kappa\in\hsclosedopen{0,\infty}$, $k,b\in\N$, $F\in\hsparen{\R^b}^{\R^k\times\Omega}$ let
\begin{equation}\llabel{evaluation-set}
 \mathbb Y_\kappa\hsparen{F}
 =\hsset*{\begin{gathered}
 e=\hsparen{k,\mathcal T}\in\hsset{k}\times\mathbb X_{\kappa,k,b}\colon
 \forall\,x\in\R^k,\ \omega\in\Omega\colon\\
 \hsparen{\#\registerrun\hsparen{\mathcal T,x\mathbin{\tupleconcat}\mathop{\tupleconcat}\nolimits_{j=1}^{\coord{\mathcal T}{3}-k}\hsparen{0},\omega}=1}\land\\
 \hsparen[\Big]{\forall\,r=\hsparen{n,\eta,v,\lambda,t}\in\registerrun\hsparen{\mathcal T,x\mathbin{\tupleconcat}\mathop{\tupleconcat}\nolimits_{j=1}^{\coord{\mathcal T}{3}-k}\hsparen{0},\omega}\colon
 \mathbf O_{\mathcal T}\hsparen{v\hsparen{n}}=F\hsparen{x,\omega}}
 \end{gathered}},
\end{equation}
for every $\kappa\in\hsclosedopen{0,\infty}$, $k,b\in\N$,
$F\in\hsparen{\R^b}^{\R^k\times\Omega}$, $e=\hsparen{k,\mathcal T}\in\mathbb Y_\kappa\hsparen{F}$ let
$\mathsf M_e=\hsparen{\mathsf M_e^1,\mathsf M_e^2,\mathsf M_e^3}
\colon\R^k\times\Omega\to\hsclosedopen{0,\infty}\times\N_0^2$
satisfy for all $x\in\R^k$, $\omega\in\Omega$,
$r=\hsparen{n,\eta,v,\lambda,t}\in\registerrun\hsparen{\mathcal T,x\mathbin{\tupleconcat}\mathop{\tupleconcat}\nolimits_{j=1}^{\coord{\mathcal T}{3}-k}\hsparen{0},\omega}$ that
\begin{equation}\llabel{evaluation-measurements}
 \mathsf M_e\hsparen{x,\omega}
 =\hsparen[\Bigg]{\sum_{j=0}^{n-1}\lambda\hsparen{j},
 \sum_{j=0}^{n-1}\mathbf1_{\hsset{\hsparen{1,3},\hsparen{1,4}}}\hsparen{t\hsparen{j}},0},
\end{equation}
and let $c\in\R$ satisfy
$c=256\hsbrackets{1+\hsparen{L_4}^2+\hsparen{L_5}^2+\hsparen{L_1}^2+\hsparen{1+4R}^2\hsparen{L_2}^2}$ \cfload[.]
Then there exist measurable $\mathcal A\colon\R^d\times\Omega\to\R^{d+1}$ and
$\mathcal H\colon\R^{d+1}\times\Omega\to\R^d\times\R^{d+1}$ such that
\begin{enumerate}[label=(\roman*)]
\item\llabel{initial}\llabel{item:oracle:initial} it holds for all $x\in\R^d$ that
$\E\hsbrackets{\mathcal A\hsparen{x}}=\hsparen{\varphi\hsparen{x},\hsparen{\grad{\varphi}}\hsparen{x}}$ and
$\LpNorm{\mathcal A\hsparen{x}}_{L^2\hsparen{\Prob;\R^{d+1}}}\le L_4+L_5+1$,
\item\llabel{coefficients}\llabel{item:oracle:coefficients} it holds for all $x,y\in\R^{d+1}$ that
$\E\hsbrackets{\mathcal H\hsparen{x}}=H\hsparen{x}$,
$\max\hsset{\LpNorm{\mathcal H\hsparen{x}}_{L^2\hsparen{\Prob;\R^d\times\R^{d+1}}},\supnorm{H}_\infty}
\le2+L_1+\hsparen{1+4R}L_2$,
$\lipconstant\hsparen{H}\le64\hsparen{1+R}\hsparen{1+L_2+L_3}$, and
$\hsabs{H\hsparen{x}-H\hsparen{y}}\le64\hsparen{1+R}\hsparen{1+L_2+L_3}\hsabs{x-y}$,
and
\item\llabel{work} for all $\kappa\in\hsclosedopen{0,\infty}$ there exist
$e_0\in\mathbb Y_{\kappa}\hsparen{\mathcal A}$,
$e_1\in\mathbb Y_{\kappa}\hsparen{\hsparen{\hsparen{p,q}\mapsto p\mathbin{\tupleconcat}q}\circ\mathcal H}$ such that for all
$x\in\R^d$, $w\in\R^{d+1}$, $\omega\in\Omega$ it holds that
$\mathsf M_{e_0}^3\hsparen{x,\omega}=\mathsf M_{e_1}^3\hsparen{w,\omega}=0$,
$\max\hsset{\mathsf M_{e_0}^2\hsparen{x,\omega},\mathsf M_{e_1}^2\hsparen{w,\omega}}
\le\hsceil{c\hsparen{d+1}}$,
$\mathsf M_{e_0}^1\hsparen{x,\omega}\le c\hsparen{d+1}^2$, and
$\mathsf M_{e_1}^1\hsparen{w,\omega}\le c\hsparen{d+1}^2+\kappa$.
\end{enumerate}
\cfout
\end{athm}
\begin{aproof}
Throughout this proof let $Q\in\R$ satisfy
$Q=2\hsparen{L_1}^2+4\hsparen{1+2R\hsparen{2-\rho}}^2\hsparen{L_2}^2\hsparen{d+3}$, let $I,J\in\N$ satisfy
\begin{equation}\llabel{sampling-counts}
 I=\max\hsset{1,\hsceil{\hsparen{L_4}^2+2\hsparen{L_5}^2\hsparen{d+2}}}
 \qquad\text{and}\qquad
 J=\max\hsset{1,\hsceil{Q}},
\end{equation}
for every $i\in\N$ let $\mathbf Z_i\colon\R^d\times\Omega\to\R^{d+1}$ satisfy for all $x\in\R^d$ that
\begin{equation}\llabel{eq:oracle:initial-raw}
 \mathbf Z_i\hsparen{x}
 =\hsparen[\bigg]{\frac{g\hsparen{x+h\xi_i}+g\hsparen{x-h\xi_i}}{2},
 \frac{\xi_i\hsbrackets{g\hsparen{x+h\xi_i}-g\hsparen{x-h\xi_i}}}{2h}},
\end{equation}
for every $i\in\N$ let $\mathbf U_i\colon\R^{d+1}\times\Omega\to\R$ and
$\mathbf V_i=\hsparen{\mathbf V_{i,1},\mathbf V_{i,2}}\colon\R^{d+1}\times\Omega\to\R\times\R^d$
satisfy for all $w\in\R^{d+1}$ that
$\mathbf U_i\hsparen{w}=\frac{f\hsparen{w+\delta\zeta_i}+f\hsparen{w-\delta\zeta_i}}{2}$ and
\begin{equation}\llabel{eq:oracle:coefficient-raw-components}
 \mathbf V_i\hsparen{w}
 =\frac{\zeta_i\hsbrackets{f\hsparen{w+\delta\zeta_i}-f\hsparen{w-\delta\zeta_i}}}{2\delta},
\end{equation}
for every $i\in\N$ let $\mathbf Y_i\colon\R^{d+1}\times\Omega\to\R^d\times\R^{d+1}$
satisfy for all $w=\hsparen{w_1,w_2}\in\R\times\R^d$ that
\begin{equation}\llabel{eq:oracle:coefficient-raw}
 \mathbf Y_i\hsparen{w}
 =\hsparen{\mathbf V_{i,2}\hsparen{w},
 \hsparen{\mathbf U_i\hsparen{w}-\hsparen{1-\rho}\hsinner{\mathbf V_{i,2}\hsparen{w},w_2},\mathbf V_{i,1}\hsparen{w}w_2}},
\end{equation}
and let $\mathcal A\colon\R^d\times\Omega\to\R^{d+1}$,
$\mathbf W\colon\R^{d+1}\times\Omega\to\R^d\times\R^{d+1}$, and
$\mathcal H\colon\R^{d+1}\times\Omega\to\R^d\times\R^{d+1}$ satisfy for all $x\in\R^d$, $z\in\R^{d+1}$ that
$\mathcal H\hsparen{z}=\mathbf W\hsparen{\mathfrak C\hsparen{z}}$,
\begin{equation}\llabel{averages}
 \mathcal A\hsparen{x}=\frac{1}{I}\sum_{i=1}^{I}\mathbf Z_i\hsparen{x},
 \qquad\text{and}\qquad
 \mathbf W\hsparen{z}=\frac{1}{J}\sum_{i=1}^{J}\mathbf Y_i\hsparen{z}\ifnocf.
\end{equation}
\cfload[.]
\startnewargseq
\argument{
 \lref{regularizations};
 the assumption that $\supnorm{g}_\infty\le L_4$;
 the assumption that $\lipconstant\hsparen{g}\le L_5$;
 the assumption that $\varphi\in C^\infty\hsparen{\R^d,\R}$;
}{that
\begin{equation}\llabel{initial-regularity}
 \supnorm{\varphi}_\infty\le L_4,
 \qquad \lipconstant\hsparen{\varphi}\le L_5,
 \qquad\text{and}\qquad
 \supnorm{\grad{\varphi}}_\infty\le L_5\dott
\end{equation}}
\argument{
 \lref{regularizations}; \lref{eq:oracle:initial-raw};
 \cref{lem:oracle:symmetric} (applied for every $i\in\N$, $x\in\R^d$ with
 $d\curvearrowleft d$, $L\curvearrowleft L_5$, $s\curvearrowleft h$, $w\curvearrowleft x$,
 $f\curvearrowleft g$, $\hsparen{\Omega,\mathcal A,\Prob}\curvearrowleft\hsparen{\Omega,\mathcal S,\Prob}$,
 $G\curvearrowleft\xi_i$, $\Phi\curvearrowleft\varphi$,
 $U\curvearrowleft\frac{g\hsparen{x+h\xi_i}+g\hsparen{x-h\xi_i}}{2}$,
 $V\curvearrowleft\frac{\xi_i\hsbrackets{g\hsparen{x+h\xi_i}-g\hsparen{x-h\xi_i}}}{2h}$
 in the notation of \cref{lem:oracle:symmetric});
 the assumption that $\supnorm{g}_\infty\le L_4$;
 the assumption that $\lipconstant\hsparen{g}\le L_5$;
 the assumption that $\xi_i$, $i\in\N$, are \iid;
 the assumption that for all $i\in\N$ it holds that $\xi_i$ is a standard normal \RV;
}{that for all $i\in\N$, $x\in\R^d$ it holds that
$\E\hsbrackets{\mathbf Z_i\hsparen{x}}=\hsparen{\varphi\hsparen{x},\hsparen{\grad{\varphi}}\hsparen{x}}$ and
\begin{equation}\llabel{eq:initial-sample}
 \E\hsbrackets{\hsabs{\mathbf Z_i\hsparen{x}}^2}
 \le\hsparen{L_4}^2+2\hsparen{L_5}^2\hsparen{d+2}\dott
\end{equation}}
\argument{
 \lref{sampling-counts}; \lref{eq:oracle:initial-raw}; \lref{averages}; \lref{initial-regularity};
 \lref{eq:initial-sample};
 the assumption that $\xi_i$, $i\in\N$, are \iid;
 Bienaym\'e's identity;
}{that for all $x\in\R^d$ it holds that
$\E\hsbrackets{\mathcal A\hsparen{x}}=\hsparen{\varphi\hsparen{x},\hsparen{\grad{\varphi}}\hsparen{x}}$ and
\begin{equation}\llabel{initial-average-moment}
 \begin{aligned}
 \E\hsbrackets{\hsabs{\mathcal A\hsparen{x}}^2}
 &=\hsabs{\hsparen{\varphi\hsparen{x},\hsparen{\grad{\varphi}}\hsparen{x}}}^2
 +\frac{\E\hsbrackets{\hsabs{\mathbf Z_1\hsparen{x}-\E\hsbrackets{\mathbf Z_1\hsparen{x}}}^2}}{I}\\
 &\le\hsparen{L_4+L_5}^2
 +\frac{\hsparen{L_4}^2+2\hsparen{L_5}^2\hsparen{d+2}}{I}
 \le\hsparen{L_4+L_5}^2+1\le\hsparen{L_4+L_5+1}^2\dott
 \end{aligned}
\end{equation}}
\argument{\lref{initial-average-moment};}{\lref{initial}\dott}
\startnewargseq
\argument{
 \lref{regularizations}; \lref{eq:oracle:coefficient-raw-components};
 \cref{lem:oracle:symmetric} (applied for every $i\in\N$, $w\in\R^{d+1}$ with
 $d\curvearrowleft \hsparen{d+1}$, $L\curvearrowleft L_2$, $s\curvearrowleft\delta$, $w\curvearrowleft w$,
 $f\curvearrowleft f$, $\hsparen{\Omega,\mathcal A,\Prob}\curvearrowleft\hsparen{\Omega,\mathcal S,\Prob}$,
 $G\curvearrowleft\zeta_i$, $\Phi\curvearrowleft\Phi$,
 $U\curvearrowleft\mathbf U_i\hsparen{w}$, $V\curvearrowleft\mathbf V_i\hsparen{w}$
 in the notation of \cref{lem:oracle:symmetric});
 the assumption that $\supnorm{f}_\infty\le L_1$;
 the assumption that $\lipconstant\hsparen{f}\le L_2$;
 the assumption that $\zeta_i$, $i\in\N$, are \iid;
 the assumption that for all $i\in\N$ it holds that $\zeta_i$ is a standard normal \RV;
}{that for all $i\in\N$, $w\in\R^{d+1}$ it holds that
$\E\hsbrackets{\mathbf U_i\hsparen{w}}=\Phi\hsparen{w}$,
$\E\hsbrackets{\mathbf V_i\hsparen{w}}=\hsparen{\grad{\Phi}}\hsparen{w}$,
$\hsabs{\mathbf U_i\hsparen{w}}\le L_1$, and
\begin{equation}\llabel{eq:oracle:score-moment}
 \E\hsbrackets{\hsabs{\mathbf V_i\hsparen{w}}^2}\le2\hsparen{d+3}\hsparen{L_2}^2\dott
\end{equation}}
\argument{
 \lref{regularizations};
 \cref{lem:oracle:curvature} (applied with $d\curvearrowleft d+1$, $L\curvearrowleft L_2$,
 $K\curvearrowleft L_3$, $\delta\curvearrowleft\delta$, $f\curvearrowleft f$,
 $\hsparen{\Omega,\mathcal A,\Prob}\curvearrowleft\hsparen{\Omega,\mathcal S,\Prob}$,
 $G\curvearrowleft\zeta_1$, $\Phi\curvearrowleft\Phi$
 in the notation of \cref{lem:oracle:curvature});
 the assumption that $\supnorm{f}_\infty\le L_1$;
 the assumption that $\lipconstant\hsparen{f}\le L_2$;
 the assumption that $\lipconstant\hsparen{\grad{f}}\le L_3$;
 the assumption that $\zeta_1$ is a standard normal \RV;
}{that
\begin{equation}\llabel{coefficient-regularity}
 \supnorm{\Phi}_\infty\le L_1,
 \qquad \supnorm{\grad{\Phi}}_\infty\le L_2,
 \qquad\text{and}\qquad
 \lipconstant\hsparen{\grad{\Phi}}\le L_3\dott
\end{equation}}
\argument{
 \lref{eq:oracle:coefficient-map}; \lref{eq:oracle:coefficient-raw};
 \lref{eq:oracle:score-moment}; \lref{coefficient-regularity};
 the assumption that $\supnorm{\mathfrak C}_\infty\le2R$;
 the Cauchy--Schwarz inequality;
 the triangle inequality;
}{that for all $i\in\N$, $z\in\R^{d+1}$ it holds that
$\E\hsbrackets{\mathbf Y_i\hsparen{\mathfrak C\hsparen{z}}}=H\hsparen{z}$,
$\hsabs{\mathbf Y_i\hsparen{\mathfrak C\hsparen{z}}}\le L_1+\hsparen{1+2R\hsparen{2-\rho}}\hsabs{\mathbf V_i\hsparen{\mathfrak C\hsparen{z}}}$,
\begin{equation}\llabel{eq:coefficient-sample}
 \hsabs{H\hsparen{z}}\le L_1+\hsparen{1+2R\hsparen{2-\rho}}L_2,
 \quad\text{and}\quad
 \E\hsbrackets{\hsabs{\mathbf Y_i\hsparen{\mathfrak C\hsparen{z}}}^2}
 \le Q\dott
\end{equation}}
\argument{
 \lref{sampling-counts}; \lref{eq:oracle:coefficient-raw-components};
 \lref{eq:oracle:coefficient-raw}; \lref{averages}; \lref{eq:coefficient-sample};
 the assumption that $\zeta_i$, $i\in\N$, are \iid;
 the fact that $1+2R\hsparen{2-\rho}\le1+4R$;
 Bienaym\'e's identity;
}{that for all $z\in\R^{d+1}$ it holds that $\E\hsbrackets{\mathcal H\hsparen{z}}=H\hsparen{z}$ and
\begin{equation}\llabel{coefficient-average-moment}
 \begin{aligned}
 \E\hsbrackets{\hsabs{\mathcal H\hsparen{z}}^2}
 &=\hsabs{H\hsparen{z}}^2
 +\frac{\E\hsbrackets{\hsabs{\mathbf Y_1\hsparen{\mathfrak C\hsparen{z}}-H\hsparen{z}}^2}}{J}\\
 &\le\hsparen{L_1+\hsparen{1+2R\hsparen{2-\rho}}L_2}^2+\frac{Q}{J}
 \le\hsparen{2+L_1+\hsparen{1+4R}L_2}^2\dott
 \end{aligned}
\end{equation}}
\argument{
 \lref{eq:oracle:coefficient-map}; \lref{coefficient-regularity};
 the Cauchy--Schwarz inequality;
 the triangle inequality;
}{that for all $u,v\in\R^{d+1}$ with $\max\hsset{\hsabs{u},\hsabs{v}}\le2R$ it holds that
\begin{equation}\llabel{unclamped-modulus}
 \hsabs{\phi\hsparen{u}-\phi\hsparen{v}}+\hsabs{\psi\hsparen{u}-\psi\hsparen{v}}
 \le\hsbrackets{3L_2+\hsparen{1+4R}L_3}\hsabs{u-v}\dott
\end{equation}}
\argument{
 \lref{eq:oracle:coefficient-map}; \lref{unclamped-modulus};
 the assumption that $\lipconstant\hsparen{\mathfrak C}\le1$;
 the assumption that $\supnorm{\mathfrak C}_\infty\le2R$;
 the fact that $3L_2+\hsparen{1+4R}L_3\le64\hsparen{1+R}\hsparen{1+L_2+L_3}$;
 }{that \llabel{coefficient-modulus}for all $x,y\in\R^{d+1}$ it holds that
$\hsabs{H\hsparen{x}-H\hsparen{y}}\le64\hsparen{1+R}\hsparen{1+L_2+L_3}\hsabs{x-y}$\dott}
\argument{
 \lref{eq:coefficient-sample}; \lref{coefficient-average-moment};
 \lref{coefficient-modulus};
}{\lref{coefficients}\dott}
\startnewargseq
\argument{
 \lref{eq:oracle:initial-raw}; \lref{eq:oracle:coefficient-raw-components};
 \lref{eq:oracle:coefficient-raw}; \lref{averages};
 the assumption that $f$ and $g$ are continuous;
 the assumption that $\lipconstant\hsparen{\mathfrak C}\le1$;
 the assumption that for all $i\in\N$ it holds that $\xi_i$ and $\zeta_i$ are measurable;
}{that $\mathcal A$ and $\mathcal H$ are measurable\dott}
\argument{
 \lref{sampling-counts};
 the fact that $1+2R\hsparen{2-\rho}\le1+4R$;
}{that
\begin{equation}\llabel{count-bounds}
 \max\hsset{I,J}\le\frac{c\hsparen{d+1}}{32},
 \quad 2\max\hsset{I,J}\le\hsceil{c\hsparen{d+1}},
 \quad\text{and}\quad
 13\hsparen{d+1}\max\hsset{I,J}\le c\hsparen{d+1}^2\dott
\end{equation}}
\argument{
 the fact that for all $x\in\N_0\cap\hsbrackets{0,10}$ it holds that
 $\mathsf{charge}\hsparen{x}=\mathbf1_{\hsbrackets{3,10}}\hsparen{x}$;
 \cref{set:cost:work.input-loading};
 \cref{set:cost:work.work-sequence};
 \cref{set:cost:work.work-operation};
 \lref{oracle-dimensions}; \lref{oracle-domains}; \lref{oracle-values};
 \lref{evaluation-oracles}; \lref{evaluation-programs};
 \lref{evaluation-output}; \lref{evaluation-set}; \lref{evaluation-measurements};
 \lref{eq:oracle:initial-raw}; \lref{eq:oracle:coefficient-raw-components};
 \lref{eq:oracle:coefficient-raw}; \lref{averages};
 the assumption that $h>0$;
 the assumption that $\delta>0$;
 the fact that $I,J\in\N$;
}{that for all $\kappa\in\hsclosedopen{0,\infty}$ there exist
$\mathbf e_{\kappa}\in\mathbb Y_{\kappa}\hsparen{\mathcal A}$,
$\mathbf f_{\kappa}\in\mathbb Y_{\kappa}\hsparen{\hsparen{\hsparen{p,q}\mapsto p\mathbin{\tupleconcat}q}\circ\mathcal H}$ such that for all
$x\in\R^d$, $y\in\R^{d+1}$, $\omega\in\Omega$ it holds that
\begin{equation}\llabel{evaluation-counts}
 \hsparen{\mathsf M_{\mathbf e_{\kappa}}^3\hsparen{x,\omega},
 \mathsf M_{\mathbf f_{\kappa}}^3\hsparen{y,\omega}}=\hsparen{0,0},
 \quad
 \hsparen{\mathsf M_{\mathbf e_{\kappa}}^2\hsparen{x,\omega},
 \mathsf M_{\mathbf f_{\kappa}}^2\hsparen{y,\omega}}=\hsparen{2I,2J},
\end{equation}
\begin{equation}\llabel{evaluation-costs}
 \mathsf M_{\mathbf e_{\kappa}}^1\hsparen{x,\omega}\le\hsparen{6d+5}I+d+1,
 \qquad\text{and}\qquad
 \mathsf M_{\mathbf f_{\kappa}}^1\hsparen{y,\omega}\le\hsparen{10d+12}J+2d+1+\kappa\dott
\end{equation}}
\argument{
 \lref{count-bounds}; \lref{evaluation-counts}; \lref{evaluation-costs};
 the fact that $6d+5\le6\hsparen{d+1}$;
 the fact that $10d+12\le11\hsparen{d+1}$;
 the fact that $\min\hsset{I,J}\ge1$;
}{\lref{work}\dott}
\end{aproof}

\begin{athm}{proposition}{prop:oracle:auxiliary}
Assume \cref{set:oracle:modulus}, let $\rho\in\hsset{0,1}$, $r\in\R$ satisfy
$r=1+e^{\mathfrak{C}_2T}\hsparen{\mathfrak{C}_3+T\mathfrak{C}_1+\mathfrak{C}_4}$,
let $\phi\colon\R\to\R$ satisfy for all $q\in\R$ that
\begin{equation}\llabel{cutoff}
 \begin{split}
 \textstyle \phi\hsparen{q}
 =1-10\hsparen{\clip_{0,1}\hsparen{\frac{q-r^2}{3r^2}}}^3+15\hsparen{\clip_{0,1}\hsparen{\frac{q-r^2}{3r^2}}}^4
 -6\hsparen{\clip_{0,1}\hsparen{\frac{q-r^2}{3r^2}}}^5,
 \end{split}
\end{equation}
for every $d\in\N$ let $\mathbf P_d\colon\R^{d+1}\to\R^{d+1}$ satisfy for all $z\in\R^{d+1}$ that
\begin{equation}\llabel{extension-argument}
 \mathbf P_d\hsparen{z}
 =\frac{4r^4z}{4r^4+\hsparen{\max\hsset{0,\hsabs{z}^2-r^2}}^2},
\end{equation}
for every $d\in\N$ let
\begin{equation}\llabel{extension-choice}
 f_d\in\hsset{\hsparen{\R^{d+1}\ni z\mapsto\phi\hsparen{\hsabs{z}^2}F_d\hsparen{z}},F_d\circ\mathbf P_d},
\end{equation}
for every $d\in\N$ let $u_d=\hsparen{u_d\hsparen{t,x}}_{\hsparen{t,x}\in\hsbrackets{0,T}\times\R^d}
\in C\hsparen{\hsbrackets{0,T}\times\R^d,\R}$ be a \mildsolution\ solution of $\hsparen{F_d,g_d}$,
let $\hsparen{\Omega,\mathcal S,\Prob}$ be a probability space,
for every $d\in\N$ let $\xi_{d,i}\colon\Omega\to\R^d$, $i\in\N$, be \iid\ standard normal \RVs\
and let $\zeta_{d,i}\colon\Omega\to\R^{d+1}$, $i\in\N$, be \iid\ standard normal \RVs,
assume for all $d\in\N$ that
$\hsparen{\xi_{d,1},\xi_{d,2},\ldots}$ and $\hsparen{\zeta_{d,1},\zeta_{d,2},\ldots}$ are independent,
for every $d\in\N$ let $\alpha_d=\hsparen{\alpha_{d,1},\alpha_{d,2},\alpha_{d,3},\alpha_{d,4}}=\hsparen{1,1,d+1,d}$,
$\beta_d=\hsparen{\beta_{d,1},\beta_{d,2},\beta_{d,3},\beta_{d,4}}=\hsparen{d,d+1,1,1}$,
let $U_{(d,1)}=U_{(d,2)}=\N$, $U_{(d,3)}=\R^{d+1}$, $U_{(d,4)}=\R^d$,
for every $d\in\N$, $j\in\hsset{1,2,3,4}$ let
$\mathsf F_{(d,j)}\colon\Omega\times U_{(d,j)}\to\R^{\beta_{d,j}}$
satisfy for all $\omega\in\Omega$, $i\in\N$, $x\in\R^d$, $y\in\R^{d+1}$ that
\begin{equation}\llabel{supplied-values}
 \begin{gathered}
 \mathsf F_{(d,1)}\hsparen{\omega,i}=\xi_{d,i}\hsparen{\omega},\qquad
 \mathsf F_{(d,2)}\hsparen{\omega,i}=\zeta_{d,i}\hsparen{\omega},\\
 \mathsf F_{(d,3)}\hsparen{\omega,y}=\hsparen{F_d\hsparen{y}},\qquad\text{and}\qquad
 \mathsf F_{(d,4)}\hsparen{\omega,x}=\hsparen{g_d\hsparen{x}},
 \end{gathered}
\end{equation}
for every $d\in\N$, $j\in\hsset{1,2,3,4}$ let
$\mathsf u_{(d,j)}\colon\Omega\times U_{(d,j)}\to\hsclosedopen{0,\infty}$
satisfy for all $\omega\in\Omega$, $z\in U_{(d,j)}$ that
\begin{equation}\llabel{supplied-charges}
 \mathsf u_{(d,j)}\hsparen{\omega,z}
 =d\mathbf1_{\hsset{1}}\hsparen{j}+\hsparen{d+1}\mathbf1_{\hsset{2}}\hsparen{j}
 +\mathbf1_{\hsset{3,4}}\hsparen{j},
\end{equation}
and for every $d\in\N$ let
$\mathcal D_d=\hsparen{\alpha_{d,j},\beta_{d,j},U_{(d,j)},\mathsf F_{(d,j)},\mathsf u_{(d,j)}}_{j\in\hsset{1,2,3,4}}$ \cfload[.]
Then there exist $R,c\in\hsparen{0,\infty}$ such that for all $d\in\N$, $\varepsilon\in\hsopenclosed{0,1}$ there exist
$h,\delta\in\hsopenclosed{0,1}$,
$\Phi=\hsparen{\Phi\hsparen{y,p}}_{\hsparen{y,p}\in\R\times\R^d}\in C^\infty\hsparen{\R^{d+1},\R}$,
$\varphi\in C^\infty\hsparen{\R^d,\R}$,
$\mathfrak C\in C\hsparen{\R^{d+1},\R^{d+1}}$,
$H\in C\hsparen{\R^{d+1},\R^d\times\R^{d+1}}$,
$v=\hsparen{v\hsparen{t,x}}_{\hsparen{t,x}\in\hsbrackets{0,T}\times\R^d}\in C\hsparen{\hsbrackets{0,T}\times\R^d,\R}$,
and measurable $\mathcal A\colon\R^d\times\Omega\to\R^{d+1}$ and
$\mathcal H\colon\R^{d+1}\times\Omega\to\R^d\times\R^{d+1}$ such that
\begin{enumerate}[label=(\roman*)]
\item\llabel{data} it holds for all $x\in\R^d$, $y\in\R^{d+1}$ that
$\Phi\hsparen{y}=\E\hsbrackets{f_d\hsparen{y+\delta\zeta_{d,1}}}$ and
$\varphi\hsparen{x}=\E\hsbrackets{g_d\hsparen{x+h\xi_{d,1}}}$,
\item\llabel{clamp} it holds that $\lipconstant\hsparen{\mathfrak C}\le1$ and $\supnorm{\mathfrak C}_\infty\le2R$,
and it holds for all $y\in\R^{d+1}$ with $\hsabs{y}\le R$ that $\mathfrak C\hsparen{y}=y$,
\item\llabel{coefficients} it holds for all $y\in\R^{d+1}$, $z=\hsparen{z_1,z_2}\in\R\times\R^d$
with $\mathfrak C\hsparen{y}=z$ that
$H\hsparen{y}=\hsparen{\hsparen{\grad[p]{\Phi}}\hsparen{z},
\hsparen{\Phi\hsparen{z}-\hsparen{1-\rho}\hsinner{\hsparen{\grad[p]{\Phi}}\hsparen{z},z_2},
\hsparen{\partial_y\Phi}\hsparen{z}z_2}}$,
\item\llabel{solution} it holds that $v$ is a \mildsolution\ solution of $\hsparen{\Phi,\varphi}$,
\item\llabel{error} it holds that
$\sup_{\hsparen{t,x}\in\hsbrackets{0,T}\times\R^d}\hsabs{v\hsparen{t,x}-u_d\hsparen{t,x}}\le\varepsilon$,
\item\llabel{curvature} it holds that $1+\lipconstant\hsparen{H}\le c$,
\item\llabel{moments} it holds for all $x\in\R^d$, $y\in\R^{d+1}$ that
$\E\hsbrackets{\mathcal A\hsparen{x}}=\hsparen{\varphi\hsparen{x},\hsparen{\grad{\varphi}}\hsparen{x}}$,
$\E\hsbrackets{\mathcal H\hsparen{y}}=H\hsparen{y}$,
$\LpNorm{\mathcal A\hsparen{x}}_{L^2\hsparen{\Prob;\R^{d+1}}}\le c$,
$\LpNorm{\mathcal H\hsparen{y}}_{L^2\hsparen{\Prob;\R^d\times\R^{d+1}}}\le c$, and
$\supnorm{H}_\infty\le c$, and
\item\llabel{work} for every
$\hsparen{k,b,F}\in\hsset{\hsparen{d,d+1,\mathcal A},
\hsparen{d+1,2d+1,\hsparen{\R^d\times\R^{d+1}\ni\hsparen{p,q}\mapsto p\mathbin{\tupleconcat}q\in\R^{2d+1}}\circ\mathcal H}}$
there exists $\mathcal T\in\programspace\hsparen{\Omega,\mathcal D_d,b}$ with
$\coord{\mathcal T}{3}\ge k$ such that for all $x\in\R^k$, $\omega\in\Omega$ there exists
$\hsparen{\ell,\nu,V,\lambda,\tau}\in
\registerrun\hsparen{\mathcal T,x\mathbin{\tupleconcat}\mathop{\tupleconcat}\nolimits_{j=1}^{\coord{\mathcal T}{3}-k}\hsparen{0},\omega}$ such that
$\#\registerrun\hsparen{\mathcal T,x\mathbin{\tupleconcat}\mathop{\tupleconcat}\nolimits_{j=1}^{\coord{\mathcal T}{3}-k}\hsparen{0},\omega}=1$,
\begin{equation}\llabel{evaluation-work}
 \operatorname{sel}_{\coord{\mathcal T}{3},b}\hsparen{V\hsparen{\ell},\coord{\mathcal T}{6}}=F\hsparen{x,\omega},
 \quad\text{and}\quad
 \work\hsparen{\hsparen{\lambda\hsparen{0},\ldots,\lambda\hsparen{\ell-1}}}
 \le c\hsparen{d+1}^2.
\end{equation}
\end{enumerate}
\cfout
\end{athm}
\begin{aproof}
Throughout this proof for every $d\in\N$ let $A_d\colon\R^{d+1}\to\R$ and
$B_d\colon\R^{d+1}\to\R$ satisfy for all $z\in\R^{d+1}$ that
\begin{equation}\llabel{two-extensions}
 A_d\hsparen{z}=\phi\hsparen{\hsabs{z}^2}F_d\hsparen{z}
 \qquad\text{and}\qquad
 B_d\hsparen{z}=F_d\hsparen{\mathbf P_d\hsparen{z}}\ifnocf.
\end{equation}
\cfload[.]
\startnewargseq
\argument{
 \cref{set:oracle:modulus.eq:oracle:data}; \cref{set:oracle:modulus.eq:oracle:modulus};
 \lref{cutoff}; \lref{extension-argument}; \lref{extension-choice}; \lref{two-extensions};
 the fact that $\min\hsset{\mathfrak{C}_1,\mathfrak{C}_2,\mathfrak{C}_3,\mathfrak{C}_4}\ge0$;
 the fact that $r\ge1$;
 \cref{lem:oracle:cutoff} (applied with $R\curvearrowleft r$,
 $a\curvearrowleft\hsparen{\R\ni q\mapsto\clip_{0,1}\hsparen{\frac{q-r^2}{3r^2}}}$,
 $\chi\curvearrowleft\phi$,
 $\hsparen{f_d}_{d\in\N}\curvearrowleft\hsparen{A_d}_{d\in\N}$,
 $\hsparen{u_d}_{d\in\N}\curvearrowleft\hsparen{u_d}_{d\in\N}$
 in the notation of \cref{lem:oracle:cutoff});
 \cref{cor:oracle:nonexpansive-extension} (applied with $R\curvearrowleft r$,
 $\mathfrak K\curvearrowleft K_{2r+1}+26\mathfrak{C}_2/r$,
 $\hsparen{\varphi_d}_{d\in\N}\curvearrowleft\hsparen{\mathbf P_d}_{d\in\N}$,
 $\hsparen{\Phi_d}_{d\in\N}\curvearrowleft\hsparen{B_d}_{d\in\N}$,
 $\hsparen{u_d}_{d\in\N}\curvearrowleft\hsparen{u_d}_{d\in\N}$
 in the notation of \cref{cor:oracle:nonexpansive-extension});
 the assumption that for all $d\in\N$ it holds that $u_d$ is a \mildsolution\ solution of $\hsparen{F_d,g_d}$;
}{that there exists $K\in\hsclosedopen{1,\infty}$ which satisfies that for all $d\in\N$ it holds that
$f_d\in C^1\hsparen{\R^{d+1},\R}$, that $u_d$ is a \mildsolution\ solution of $\hsparen{f_d,g_d}$,
that $\supnorm{f_d}_\infty\le1+\mathfrak{C}_1+2r\mathfrak{C}_2$,
that $\lipconstant\hsparen{f_d}\le1+6\mathfrak{C}_2+\frac{5\mathfrak{C}_1}{2r}$, and that
\begin{equation}\llabel{extension-bounds}
 \lipconstant\hsparen{\grad{f_d}}\le K\dott
\end{equation}}
In the following let $R,Q,c,\eta\in\R$ satisfy
\begin{equation}\llabel{clamp-radius}
 R=1+e^{T\hsbrackets{2r\hsparen{1+6\mathfrak{C}_2}+5\mathfrak{C}_1}/(2r)}
 \hsparen{\mathfrak{C}_3+T\hsparen{1+\mathfrak{C}_1+2r\mathfrak{C}_2}+\mathfrak{C}_4},
\end{equation}
\begin{equation}\llabel{observation-constant}
 \textstyle Q=256\hsbrackets{1+\hsparen{\mathfrak{C}_3}^2+\hsparen{\mathfrak{C}_4}^2+\hsparen{1+\mathfrak{C}_1+2r\mathfrak{C}_2}^2}+256\hsparen{1+4R}^2\hsparen{1+6\mathfrak{C}_2+\frac{5\mathfrak{C}_1}{2r}}^2,
\end{equation}
\begin{equation}\llabel{constants}
 c=1+64\hsparen{1+R}\hsparen{2+6\mathfrak{C}_2+\frac{5\mathfrak{C}_1}{2r}+K}+128\hsparen{1+Q},
\end{equation}
and
\begin{equation}\llabel{width-factor}
 \eta=\frac{1}{1+e^{T\hsbrackets{2r\hsparen{1+6\mathfrak{C}_2}+5\mathfrak{C}_1}/(2r)}\hsparen{\mathfrak{C}_4+TK}}\ifnocf.
\end{equation}
\cfload[.]
\startnewargseq
\argument{
 \lref{clamp-radius}; \lref{observation-constant}; \lref{constants}; \lref{width-factor};
 the fact that $\min\hsset{\mathfrak{C}_1,\mathfrak{C}_2,\mathfrak{C}_3,\mathfrak{C}_4}\ge0$;
 the fact that $r\ge1$;
 the fact that $K\ge1$;
}{that $R>0$, $Q>0$, $c>0$, $0<\eta\le1$,
$\mathfrak{C}_3+\mathfrak{C}_4+1\le c$,
$3+\mathfrak{C}_1+2r\mathfrak{C}_2+\hsparen{1+4R}\hsparen{1+6\mathfrak{C}_2+\frac{5\mathfrak{C}_1}{2r}}\le c$, and
\begin{equation}\llabel{constant-bounds}
 \textstyle 1+64\hsparen{1+R}\hsparen{2+6\mathfrak{C}_2+\frac{5\mathfrak{C}_1}{2r}+K}\le c\dott
\end{equation}}
\argument{
 \cref{set:oracle:modulus.value-query-data};
 \cref{lem:oracle:clamp} (applied for every $d\in\N$ with $d\curvearrowleft d+1$,
 $R\curvearrowleft R$, $p\curvearrowleft\mathsf{query}_d$ in the notation of \cref{lem:oracle:clamp});
 the fact that $R>0$;
}{that for all $d\in\N$ there exist $\mathbf C_d\in C\hsparen{\R^{d+1},\R^{d+1}}$,
$\mathbf q_d\in\mathsf{Procedure}$ which satisfy that
$\mathsf{Input}_{\mathbf q_d}=\R^{d+1}$, that $\mathsf{Seed}_{\mathbf q_d}=\hsset{\varnothing}$,
that $\mathsf{Dim}_{\mathbf q_d}=\mathsf{OutDim}_{\mathbf q_d}=d+1$,
that for all $j\in\N\cap\hsbrackets{1,\mathsf{Lines}_{\mathbf q_d}}$ it holds that
$\coord{\mathsf{op}_{\mathbf q_d,j}}{1}\in\hsset{0,1,\ldots,6}$,
that for all $z\in\R^{d+1}$ it holds that
\begin{equation}\llabel{clamp-evaluation}
 \mathsf{Result}_{\mathbf q_d}\hsparen{z,\varnothing}=\mathbf C_d\hsparen{z}
 \quad\text{and}\quad
 \work\hsparen{\hsparen{-1,\hsparen{\mathbf q_d,z,\varnothing}}}\le29\hsparen{d+1},
\end{equation}
that $\lipconstant\hsparen{\mathbf C_d}\le1$, that $\supnorm{\mathbf C_d}_\infty\le2R$,
and that for all $y\in\R^{d+1}$ with $\hsabs{y}\le R$ it holds that
\begin{equation}\llabel{clamp-properties}
 \mathbf C_d\hsparen{y}=y\dott
\end{equation}}
In the following for every $d\in\N$, $\varepsilon\in\hsopenclosed{0,1}$ let $\Phi_{d,\varepsilon}=\hsparen{\Phi_{d,\varepsilon}\hsparen{y,p}}_{\hsparen{y,p}\in\R\times\R^d}\colon\R^{d+1}\to\R$
and $\varphi_{d,\varepsilon}\colon\R^d\to\R$ satisfy for all $x\in\R^d$, $y\in\R^{d+1}$ that
\begin{equation}\llabel{regularizations}
\textstyle \Phi_{d,\varepsilon}\hsparen{y}=\E\hsbrackets[\big]{f_d\hsparen{y+\frac{\eta\varepsilon\zeta_{d,1}}{d+1}}}
 \qquad\text{and}\qquad
 \varphi_{d,\varepsilon}\hsparen{x}=\E\hsbrackets[\big]{g_d\hsparen{x+\frac{\eta\varepsilon\xi_{d,1}}{d+1}}}\ifnocf.
\end{equation}
\cfload[.]
\startnewargseq
\argument{
 \cref{set:oracle:modulus.eq:oracle:data};
 \lref{extension-bounds}; \lref{constant-bounds}; \lref{regularizations};
 the fact that for all $d\in\N$, $\varepsilon\in\hsopenclosed{0,1}$ it holds that $0<\frac{\eta\varepsilon}{d+1}\le1$;
 \cref{lem:oracle:curvature} (applied for every $d\in\N$, $\varepsilon\in\hsopenclosed{0,1}$ with
 $d\curvearrowleft d+1$, $L\curvearrowleft \hsparen{1+6\mathfrak{C}_2+\frac{5\mathfrak{C}_1}{2r}}$, $K\curvearrowleft K$, $\delta\curvearrowleft\frac{\eta\varepsilon}{d+1}$,
 $f\curvearrowleft f_d$, $\hsparen{\Omega,\mathcal A,\Prob}\curvearrowleft\hsparen{\Omega,\mathcal S,\Prob}$,
 $G\curvearrowleft\zeta_{d,1}$, $\Phi\curvearrowleft\Phi_{d,\varepsilon}$
 in the notation of \cref{lem:oracle:curvature});
 \cref{lem:oracle:symmetric} (applied for every $d\in\N$, $\varepsilon\in\hsopenclosed{0,1}$ with
 $d\curvearrowleft d$, $L\curvearrowleft\mathfrak{C}_4$, $s\curvearrowleft \frac{\eta\varepsilon}{d+1}$,
 $w\curvearrowleft0_{\R^d}$, $f\curvearrowleft g_d$,
 $\hsparen{\Omega,\mathcal A,\Prob}\curvearrowleft\hsparen{\Omega,\mathcal S,\Prob}$,
 $G\curvearrowleft\xi_{d,1}$, $\Phi\curvearrowleft\varphi_{d,\varepsilon}$,
 $U\curvearrowleft\frac{1}{2}\hsbrackets{g_d\hsparen{\frac{\eta\varepsilon\xi_{d,1}}{d+1}}+g_d\hsparen{-\frac{\eta\varepsilon\xi_{d,1}}{d+1}}}$,
 $V\curvearrowleft\frac{\hsparen{d+1}\xi_{d,1}}{2\eta\varepsilon}\hsbrackets{g_d\hsparen{\frac{\eta\varepsilon\xi_{d,1}}{d+1}}-g_d\hsparen{-\frac{\eta\varepsilon\xi_{d,1}}{d+1}}}$
 in the notation of \cref{lem:oracle:symmetric});
 the assumption that for all $d\in\N$ it holds that $\xi_{d,1}$ and $\zeta_{d,1}$ are standard normal \RVs;
}{that for all $d\in\N$, $\varepsilon\in\hsopenclosed{0,1}$ it holds that
$\Phi_{d,\varepsilon}\in C^\infty\hsparen{\R^{d+1},\R}$,
$\varphi_{d,\varepsilon}\in C^\infty\hsparen{\R^d,\R}$,
$\supnorm{\Phi_{d,\varepsilon}}_\infty\le \hsparen{1+\mathfrak{C}_1+2r\mathfrak{C}_2}$,
$\lipconstant\hsparen{\Phi_{d,\varepsilon}}\le \hsparen{1+6\mathfrak{C}_2+\frac{5\mathfrak{C}_1}{2r}}$,
$\supnorm{\varphi_{d,\varepsilon}}_\infty\le\mathfrak{C}_3$,
$\lipconstant\hsparen{\varphi_{d,\varepsilon}}\le\mathfrak{C}_4$,
$\lipconstant\hsparen{\grad{\Phi_{d,\varepsilon}}}\le K$,
\begin{equation}\llabel{regularized-bounds}
 \supnorm{\Phi_{d,\varepsilon}-f_d}_\infty\le\frac{K\eta^2\varepsilon^2}{2\hsparen{d+1}},
 \qquad\text{and}\qquad
 \supnorm{\varphi_{d,\varepsilon}-g_d}_\infty\le\frac{\mathfrak{C}_4\eta\varepsilon\sqrt d}{d+1}\dott
\end{equation}}
\argument{
 \lref{regularized-bounds};
 \cref{prop:analytic:solution-h} (applied for every $d\in\N$, $\varepsilon\in\hsopenclosed{0,1}$ with
 $d\curvearrowleft d$, $T\curvearrowleft T$, $L_1\curvearrowleft \hsparen{1+\mathfrak{C}_1+2r\mathfrak{C}_2}$, $L_2\curvearrowleft \hsparen{1+6\mathfrak{C}_2+\frac{5\mathfrak{C}_1}{2r}}$,
 $L_3\curvearrowleft0$, $L_4\curvearrowleft\mathfrak{C}_3$, $L_5\curvearrowleft\mathfrak{C}_4$,
 $F\curvearrowleft\Phi_{d,\varepsilon}$, $g\curvearrowleft\varphi_{d,\varepsilon}$
 in the notation of \cref{prop:analytic:solution-h});
}{that \llabel{auxiliary-solutions}for all $d\in\N$, $\varepsilon\in\hsopenclosed{0,1}$ there exists
$v_{d,\varepsilon}=\hsparen{v_{d,\varepsilon}\hsparen{t,x}}_{\hsparen{t,x}\in\hsbrackets{0,T}\times\R^d}
\in C\hsparen{\hsbrackets{0,T}\times\R^d,\R}$ which satisfies that
$v_{d,\varepsilon}$ is a \mildsolution\ solution of $\hsparen{\Phi_{d,\varepsilon},\varphi_{d,\varepsilon}}$\dott}
\argument{
 \cref{set:oracle:modulus.eq:oracle:data};
 \lref{extension-bounds}; \lref{width-factor}; \lref{constant-bounds}; \lref{regularized-bounds};
 \lref{auxiliary-solutions};
 \cref{lem:analytic:comparison-h} (applied for every $d\in\N$, $\varepsilon\in\hsopenclosed{0,1}$ with
 $d\curvearrowleft d$, $T\curvearrowleft T$, $L_1\curvearrowleft \hsparen{1+6\mathfrak{C}_2+\frac{5\mathfrak{C}_1}{2r}}$, $L_2\curvearrowleft0$,
 $L_3\curvearrowleft\max\hsset{\mathfrak{C}_3,\mathfrak{C}_4}$,
 $L_4\curvearrowleft\frac{\mathfrak{C}_4\eta\varepsilon\sqrt d}{d+1}$,
 $L_5\curvearrowleft \frac{K\eta^2\varepsilon^2}{2\hsparen{d+1}}$,
 $F_1\curvearrowleft f_d$, $F_2\curvearrowleft\Phi_{d,\varepsilon}$,
 $g_1\curvearrowleft g_d$, $g_2\curvearrowleft\varphi_{d,\varepsilon}$,
 $\hsparen{u_1,u_2}\curvearrowleft\hsparen{u_d,v_{d,\varepsilon}}$
 in the notation of \cref{lem:analytic:comparison-h});
}{that for all $d\in\N$, $\varepsilon\in\hsopenclosed{0,1}$ it holds that
$v_{d,\varepsilon}$ is a \mildsolution\ solution of $\hsparen{\Phi_{d,\varepsilon},\varphi_{d,\varepsilon}}$ and that
\begin{equation}\llabel{eq:oracle:separate-widths}
 \begin{split}
 \sup_{\hsparen{t,x}\in\hsbrackets{0,T}\times\R^d}\hsabs{v_{d,\varepsilon}\hsparen{t,x}-u_d\hsparen{t,x}}
 &\le e^{T\hsbrackets{2r\hsparen{1+6\mathfrak{C}_2}+5\mathfrak{C}_1}/(2r)}
 \frac{\eta\varepsilon\hsparen{2\mathfrak{C}_4\sqrt d+TK\eta\varepsilon}}{2\hsparen{d+1}}\\
 &\le e^{T\hsbrackets{2r\hsparen{1+6\mathfrak{C}_2}+5\mathfrak{C}_1}/(2r)}\eta\varepsilon\hsparen{\mathfrak{C}_4+TK}\le\varepsilon\dott
 \end{split}
\end{equation}}
\argument{\lref{eq:oracle:separate-widths};}{\lref{solution,error}\dott}
\startnewargseq
\argument{
 \lref{cutoff}; \lref{extension-argument}; \lref{two-extensions};
 the fact that for all $d\in\N$, $z=\hsparen{z_1,\ldots,z_{d+1}}\in\R^{d+1}$ it holds that
 $\hsabs{z}^2=\sum_{i=1}^{d+1}\hsparen{z_i}^2$;
}{that for all $d\in\N$, $z=\hsparen{z_1,\ldots,z_{d+1}}\in\R^{d+1}$, $q\in\R$ with
$q=\clip_{0,1}\hsparen{\frac{\sum_{i=1}^{d+1}\hsparen{z_i}^2-r^2}{3r^2}}$ it holds that
\begin{equation}\llabel{arithmetic-extensions}
 \begin{aligned}
 A_d\hsparen{z}
 &=\hsbrackets{1+q^3\hsparen{-10+q\hsparen{15-6q}}}F_d\hsparen{z}\\
 \text{and}\qquad B_d\hsparen{z}
 &=F_d\hsparen[\Bigg]{\frac{4r^4z}{4r^4+\hsparen{\max\hsset{0,\sum_{i=1}^{d+1}\hsparen{z_i}^2-r^2}}^2}}\dott
 \end{aligned}
\end{equation}}
\argument{
 \cref{def:cost:register.register-selection}; \cref{def:cost:register.register-replacement};
 \cref{def:cost:register.register-arithmetic}; \cref{def:cost:register.register-instructions};
 \cref{def:cost:register.register-transition}; \cref{def:cost:register.register-input-runs};
 the fact that for all $x\in\N_0\cap\hsbrackets{0,10}$ it holds that
 $\mathsf{charge}\hsparen{x}=\mathbf1_{\hsbrackets{3,10}}\hsparen{x}$;
 \cref{set:cost:work.input-loading}; \cref{set:cost:work.register-transition};
 \cref{set:cost:work.step-recursion}; \cref{set:cost:work.execution-length}; \cref{set:cost:work.finite-execution};
 \cref{set:cost:work.program-availability}; \cref{set:cost:work.work-trace};
 \cref{set:cost:work.evaluation-work};
 \cref{set:oracle:modulus.value-query-data}; \cref{set:oracle:modulus.value-query};
 \lref{extension-choice}; \lref{arithmetic-extensions};
 the fact that $r\ge1$;
}{that for all $d\in\N$ there exists $\mathbf p_d\in\mathsf{Procedure}$ which satisfies that
$\mathsf{Input}_{\mathbf p_d}=\R^{d+1}$, that $\mathsf{Seed}_{\mathbf p_d}=\hsset{\varnothing}$,
that $\mathsf{Dim}_{\mathbf p_d}=d+1$, that $\mathsf{OutDim}_{\mathbf p_d}=1$, that
$\mathsf{Data}_{\mathbf p_d}=\mathsf{Data}_{\mathsf{query}_d}$,
that for all $j\in\N\cap\hsbrackets{1,\mathsf{Lines}_{\mathbf p_d}}$ with
$\coord{\mathsf{op}_{\mathbf p_d,j}}{1}=7$ it holds that
$\coord{\mathsf{op}_{\mathbf p_d,j}}{2}=\mathsf{index}_d$,
and that for all $z\in\R^{d+1}$ it holds that
$\mathsf{Result}_{\mathbf p_d}\hsparen{z,\varnothing}=\hsparen{f_d\hsparen{z}}$ and
\begin{equation}\llabel{extension-cost}
 \work\hsparen{\hsparen{-1,\hsparen{\mathbf p_d,z,\varnothing}}}\le32\hsparen{d+1}+1\dott
\end{equation}}
In the following for every $d\in\N$, $\varepsilon\in\hsopenclosed{0,1}$ let
$\Xi_{d,\varepsilon}\colon\R^{d+1}\to\R^d$,
$\Psi_{d,\varepsilon}\colon\R^{d+1}\to\R^{d+1}$, and
$H_{d,\varepsilon}\colon\R^{d+1}\to\R^d\times\R^{d+1}$ satisfy for all
$y=\hsparen{y_1,y_2}\in\R\times\R^d$ that
$\Xi_{d,\varepsilon}\hsparen{y}=\hsparen{\grad[p]{\Phi_{d,\varepsilon}}}\hsparen{y}$,
$H_{d,\varepsilon}\hsparen{y}=\hsparen{\Xi_{d,\varepsilon}\hsparen{\mathbf C_d\hsparen{y}},
\Psi_{d,\varepsilon}\hsparen{\mathbf C_d\hsparen{y}}}$, and
\begin{equation}\llabel{coefficient-functions}
 \Psi_{d,\varepsilon}\hsparen{y}
 =\hsparen{\Phi_{d,\varepsilon}\hsparen{y}-\hsparen{1-\rho}\hsinner{\Xi_{d,\varepsilon}\hsparen{y},y_2},
 \hsparen{\partial_y\Phi_{d,\varepsilon}}\hsparen{y}y_2}\ifnocf.
\end{equation}
\cfload[.]
\startnewargseq
\argument{
 \lref{supplied-values}; \lref{supplied-charges}; \lref{clamp-evaluation}; \lref{extension-cost};
}{that for all $d\in\N$, $x\in\R^d$, $y\in\R^{d+1}$, $\omega\in\Omega$ it holds that
\begin{equation}\llabel{query-realizations}
 \begin{gathered}
 \mathsf{Result}_{\mathbf p_d}\hsparen{y,\varnothing}=\hsparen{f_d\hsparen{y}},\qquad
 \work\hsparen{\hsparen{-1,\hsparen{\mathbf p_d,y,\varnothing}}}\le32\hsparen{d+1}+1,\\
 \mathsf{Result}_{\mathbf q_d}\hsparen{y,\varnothing}=\mathbf C_d\hsparen{y},\qquad
 \work\hsparen{\hsparen{-1,\hsparen{\mathbf q_d,y,\varnothing}}}\le29\hsparen{d+1},\\
 \mathsf F_{(d,4)}\hsparen{\omega,x}=\hsparen{g_d\hsparen{x}},\qquad
 \text{and}\quad\mathsf u_{(d,4)}\hsparen{\omega,x}=1\dott
 \end{gathered}
\end{equation}}
\argument{
 \cref{def:cost:register.register-selection}; \cref{def:cost:register.register-replacement};
 \cref{def:cost:register.register-instructions}; \cref{def:cost:register.register-transition};
 \cref{def:cost:register.register-input-runs};
 the fact that for all $x\in\N_0\cap\hsbrackets{0,10}$ it holds that
 $\mathsf{charge}\hsparen{x}=\mathbf1_{\hsbrackets{3,10}}\hsparen{x}$; \cref{set:cost:work.work-trace};
 \cref{set:cost:work.work-sequence}; \cref{set:cost:work.work-operation};
 \cref{set:oracle:modulus.value-query};
 \lref{supplied-values}; \lref{supplied-charges};
 \lref{extension-bounds}; \lref{observation-constant}; \lref{constant-bounds};
 \lref{clamp-evaluation}; \lref{clamp-properties}; \lref{regularizations};
 \lref{regularized-bounds}; \lref{extension-cost}; \lref{coefficient-functions}; \lref{query-realizations};
 the fact that for all $d\in\N$, $j\in\N\cap\hsbrackets{1,\mathsf{Lines}_{\mathbf q_d}}$ it holds that
 $\coord{\mathsf{op}_{\mathbf q_d,j}}{1}\in\hsset{0,1,\ldots,6}$;
 the fact that for all $d\in\N$, $j\in\N\cap\hsbrackets{1,\mathsf{Lines}_{\mathbf p_d}}$ with
 $\coord{\mathsf{op}_{\mathbf p_d,j}}{1}=7$ it holds that
 $\coord{\mathsf{op}_{\mathbf p_d,j}}{2}=\mathsf{index}_d$;
 the fact that for all $d\in\N$, $\varepsilon\in\hsopenclosed{0,1}$ it holds that $0<\frac{\eta\varepsilon}{d+1}\le1$;
 \cref{prop:oracle:observations} (applied for every $d\in\N$, $\varepsilon\in\hsopenclosed{0,1}$ with
 $L_1\curvearrowleft \hsparen{1+\mathfrak{C}_1+2r\mathfrak{C}_2}$, $L_2\curvearrowleft \hsparen{1+6\mathfrak{C}_2+\frac{5\mathfrak{C}_1}{2r}}$, $L_3\curvearrowleft K$,
 $L_4\curvearrowleft\mathfrak{C}_3$, $L_5\curvearrowleft\mathfrak{C}_4$, $R\curvearrowleft R$,
 $h\curvearrowleft \frac{\eta\varepsilon}{d+1}$, $d\curvearrowleft d$, $\delta\curvearrowleft\frac{\eta\varepsilon}{d+1}$,
 $\rho\curvearrowleft\rho$, $f\curvearrowleft f_d$, $g\curvearrowleft g_d$,
 $\hsparen{\Omega,\mathcal S,\Prob}\curvearrowleft\hsparen{\Omega,\mathcal S,\Prob}$,
 $\hsparen{\xi_i}_{i\in\N}\curvearrowleft\hsparen{\xi_{d,i}}_{i\in\N}$,
 $\hsparen{\zeta_i}_{i\in\N}\curvearrowleft\hsparen{\zeta_{d,i}}_{i\in\N}$,
 $\mathfrak C\curvearrowleft\mathbf C_d$, $\Phi\curvearrowleft\Phi_{d,\varepsilon}$,
 $\varphi\curvearrowleft\varphi_{d,\varepsilon}$, $\phi\curvearrowleft\Xi_{d,\varepsilon}$,
 $\psi\curvearrowleft\Psi_{d,\varepsilon}$, $H\curvearrowleft H_{d,\varepsilon}$,
 $c\curvearrowleft Q$, $\kappa\curvearrowleft29\hsparen{d+1}$ in the notation of \cref{prop:oracle:observations});
 the assumption that for all $d\in\N$ it holds that $\xi_{d,i}$, $i\in\N$, are \iid;
 the assumption that for all $d\in\N$ it holds that $\zeta_{d,i}$, $i\in\N$, are \iid;
 the assumption that for all $d,i\in\N$ it holds that $\xi_{d,i}$ and $\zeta_{d,i}$ are standard normal \RVs;
 the assumption that for all $d\in\N$ it holds that
 $\hsparen{\xi_{d,1},\xi_{d,2},\ldots}$ and $\hsparen{\zeta_{d,1},\zeta_{d,2},\ldots}$ are independent;
}{that for all $d\in\N$, $\varepsilon\in\hsopenclosed{0,1}$ there exist measurable
$\mathcal A_{d,\varepsilon}\colon\R^d\times\Omega\to\R^{d+1}$ and
$\mathcal H_{d,\varepsilon}\colon\R^{d+1}\times\Omega\to\R^d\times\R^{d+1}$ which satisfy that
for all $x\in\R^d$, $y\in\R^{d+1}$ it holds that
\begin{equation}\llabel{observation-means}
 \E\hsbrackets{\mathcal A_{d,\varepsilon}\hsparen{x}}
 =\hsparen{\varphi_{d,\varepsilon}\hsparen{x},\hsparen{\grad{\varphi_{d,\varepsilon}}}\hsparen{x}},
 \quad
 \E\hsbrackets{\mathcal H_{d,\varepsilon}\hsparen{y}}=H_{d,\varepsilon}\hsparen{y},
 \quad
 \LpNorm{\mathcal A_{d,\varepsilon}\hsparen{x}}_{L^2\hsparen{\Prob;\R^{d+1}}}\le\mathfrak{C}_3+\mathfrak{C}_4+1,
\end{equation}
\begin{equation}\llabel{coefficient-observation-moment}
 \max\hsset{\LpNorm{\mathcal H_{d,\varepsilon}\hsparen{y}}_{L^2\hsparen{\Prob;\R^d\times\R^{d+1}}},\supnorm{H_{d,\varepsilon}}_\infty}
 \le3+\mathfrak{C}_1+2r\mathfrak{C}_2+\hsparen{1+4R}\hsparen[\bigg]{1+6\mathfrak{C}_2+\frac{5\mathfrak{C}_1}{2r}},
\end{equation}
\begin{equation}\llabel{observation-bounds}
 \text{and}\qquad\lipconstant\hsparen{H_{d,\varepsilon}}\le64\hsparen{1+R}\hsparen{2+6\mathfrak{C}_2+\frac{5\mathfrak{C}_1}{2r}+K}
\end{equation}
and that for every
$\hsparen{k,b,F}\in\hsset{\hsparen{d,d+1,\mathcal A_{d,\varepsilon}},
\hsparen{d+1,2d+1,\hsparen{\R^d\times\R^{d+1}\ni\hsparen{p,q}\mapsto p\mathbin{\tupleconcat}q\in\R^{2d+1}}\circ\mathcal H_{d,\varepsilon}}}$
there exists $\mathcal T\in\programspace\hsparen{\Omega,\mathcal D_d,b}$ with
$\coord{\mathcal T}{3}\ge k$ such that for all $z\in\R^k$, $\omega\in\Omega$ there exists
$\hsparen{\ell,\nu,V,\lambda,\tau}\in
\registerrun\hsparen{\mathcal T,z\mathbin{\tupleconcat}\mathop{\tupleconcat}\nolimits_{j=1}^{\coord{\mathcal T}{3}-k}\hsparen{0},\omega}$ such that
$\#\registerrun\hsparen{\mathcal T,z\mathbin{\tupleconcat}\mathop{\tupleconcat}\nolimits_{j=1}^{\coord{\mathcal T}{3}-k}\hsparen{0},\omega}=1$,
\begin{equation}\llabel{observation-work}
 \begin{gathered}
 \operatorname{sel}_{\coord{\mathcal T}{3},b}\hsparen{V\hsparen{\ell},\coord{\mathcal T}{6}}=F\hsparen{z,\omega},\\
 \text{and}\qquad
 \work\hsparen{\hsparen{\lambda\hsparen{0},\ldots,\lambda\hsparen{\ell-1}}}
 \le Q\hsparen{d+1}^2+29\hsparen{d+1}
 +\hsceil{Q\hsparen{d+1}}\hsparen{32\hsparen{d+1}+1}\dott
 \end{gathered}
\end{equation}}
\argument{
 \lref{constant-bounds}; \lref{clamp-properties}; \lref{regularizations}; \lref{coefficient-functions};
 \lref{observation-means}; \lref{coefficient-observation-moment}; \lref{observation-bounds};
}{\lref{data,clamp,coefficients,curvature,moments}\dott}
\startnewargseq
\argument{
 \lref{observation-constant}; \lref{constants};
 the fact that for all $d\in\N$ it holds that
 $\hsceil{Q\hsparen{d+1}}\le Q\hsparen{d+1}+1$;
}{that for all $d\in\N$ it holds that
\begin{equation}\llabel{total-cost-bound}
 \begin{split}
 Q\hsparen{d+1}^2+29\hsparen{d+1}
 +\hsceil{Q\hsparen{d+1}}\hsparen{32\hsparen{d+1}+1}
 \le\hsparen{34Q+62}\hsparen{d+1}^2\le c\hsparen{d+1}^2\dott
 \end{split}
\end{equation}}
\argument{
 the fact that for all $x\in\N_0\cap\hsbrackets{0,10}$ it holds that
 $\mathsf{charge}\hsparen{x}=\mathbf1_{\hsbrackets{3,10}}\hsparen{x}$; \cref{set:cost:work.work-sequence}; \cref{set:cost:work.work-operation};
 \lref{observation-work}; \lref{total-cost-bound};
}{\lref{work}\dott}
\end{aproof}

\begin{athm}{lemma}{lem:oracle:arcsine}
Assume \cref{set:cost:work}, let $\hsparen{\Omega,\mathcal F,\Prob}$ be a probability space,
let $A\colon\Omega\to\R$ and $B\colon\Omega\to\R$ be independent standard normal \RVs,
let $a\colon\Omega\to\R$ and $b\colon\Omega\to\R$ satisfy
\begin{equation}\llabel{eq:oracle:arcsine}
  \hsparen{a,b}=
 \begin{cases}
 \hsparen{1,0}&\colon A=B=0\\
 \frac{\hsparen{\hsabs{A^2-B^2},\hsabs{2AB}}}{A^2+B^2}&\colon A^2+B^2>0
 \end{cases},
\end{equation}
and let
\begin{equation}\llabel{arithmetic-oracles}
 \begin{split}
 \mathcal D=\hsparen[\Big]{&
 \hsparen[\big]{0,1,\hsset{\varnothing},
 \hsparen{\Omega\times\hsset{\varnothing}\ni\hsparen{\omega,z}\mapsto\hsparen{A\hsparen{\omega}}\in\R},
 \hsparen{\Omega\times\hsset{\varnothing}\ni\hsparen{\omega,z}\mapsto1\in\hsclosedopen{0,\infty}}},\\
 &\hsparen[\big]{0,1,\hsset{\varnothing},
 \hsparen{\Omega\times\hsset{\varnothing}\ni\hsparen{\omega,z}\mapsto\hsparen{B\hsparen{\omega}}\in\R},
 \hsparen{\Omega\times\hsset{\varnothing}\ni\hsparen{\omega,z}\mapsto1\in\hsclosedopen{0,\infty}}}}\ifnocf.
 \end{split}
\end{equation}
\cfload[.]
Then
\begin{enumerate}[label=(\roman*)]
\item\llabel{law} it holds that $a^2+b^2=1$ and
$\hsparen{a^2}_*\hsparen{\Prob}=\operatorname{Beta}\hsparen{\frac{1}{2},\frac{1}{2}}$ and
\item\llabel{work} there exists $\mathcal T\in\programspace\hsparen{\Omega,\mathcal D,2}$ with
$\coord{\mathcal T}{3}\ge1$ such that for all $\tau\in\hsclosedopen{0,\infty}$, $\omega\in\Omega$ there exists
$\hsparen{n,\eta,v,\lambda,t}\in
\registerrun\hsparen{\mathcal T,\hsparen{\tau}\mathbin{\tupleconcat}\mathop{\tupleconcat}\nolimits_{j=1}^{\coord{\mathcal T}{3}-1}\hsparen{0},\omega}$ such that
$\#\registerrun\hsparen{\mathcal T,\hsparen{\tau}\mathbin{\tupleconcat}\mathop{\tupleconcat}\nolimits_{j=1}^{\coord{\mathcal T}{3}-1}\hsparen{0},\omega}=1$,
\begin{equation}\llabel{evaluation-work}
 \operatorname{sel}_{\coord{\mathcal T}{3},2}\hsparen{v\hsparen{n},\coord{\mathcal T}{6}}
 =\hsparen{\tau a\hsparen{\omega},\tau b\hsparen{\omega}},
 \quad\text{and}\quad
 \work\hsparen{\hsparen{\lambda\hsparen{0},\ldots,\lambda\hsparen{n-1}}}\le20.
\end{equation}
\end{enumerate}
\cfout
\end{athm}
\begin{aproof}
\startnewargseq
\argument{
 \lref{eq:oracle:arcsine};
 the assumption that $A$ and $B$ are \RVs;
 the fact that for all $x,y\in\R$ it holds that $\hsparen{x^2-y^2}^2+\hsparen{2xy}^2=\hsparen{x^2+y^2}^2$;
}{that $a$ and $b$ are measurable and that $a^2+b^2=1$\dott}
\argument{
 \lref{eq:oracle:arcsine};
 the assumption that $A$ and $B$ are independent;
 the assumption that $A$ and $B$ are standard normal \RVs;
 the fact that $\Prob\hsparen{A=B=0}=0$;
 the change of variables formula;
}{that for all $D\in\mathcal B\hsparen{\R}$ it holds that
\begin{equation}\llabel{arcsine-density}
 \begin{aligned}
 \hsparen{a^2}_*\hsparen{\Prob}\hsparen{D}
 =\frac{1}{2\pi}\int_0^{2\pi}\mathbf1_D\hsparen{\hsparen{\cos\hsparen{2\theta}}^2}\dd\theta=\int_{D\cap\hsparen{0,1}}\frac{1}{\pi\sqrt{s\hsparen{1-s}}}\dd s
 =\operatorname{Beta}\hsparen[\bigg]{\frac{1}{2},\frac{1}{2}}\hsparen{D}\dott
 \end{aligned}
\end{equation}}
\argument{\lref{arcsine-density}; the fact that $a^2+b^2=1$;}{\lref{law}\dott}
\startnewargseq
\argument{
 \lref{eq:oracle:arcsine};
}{that for all $\tau\in\hsclosedopen{0,\infty}$ it holds that
\begin{equation}\llabel{arithmetic-realization}
 \hsparen{\tau a,\tau b}
 =\begin{cases}
 \hsparen{\tau,0}&\colon A=B=0\\
 \hsparen{\frac{\tau\hsabs{A^2-B^2}}{A^2+B^2},
 \frac{2\tau\hsabs{AB}}{A^2+B^2}}&\colon A^2+B^2>0\dott
 \end{cases}
\end{equation}}
In the following let $\mathbf n\colon\Omega\to\N$ satisfy
\begin{equation}\llabel{arithmetic-record}
 \mathbf n=6+\mathbf1_{\hsparen{0,\infty}}\hsparen{A^2+B^2}
 \hsparen{9+\mathbf1_{\hsparen{0,\infty}}\hsparen{B^2-A^2}
 +\mathbf1_{\hsparen{-\infty,0}}\hsparen{AB}}\ifnocf.
\end{equation}
\cfload[.]
\startnewargseq
\argument{
 \cref{def:cost:register.register-instructions}; \cref{def:cost:register.register-transition};
 \cref{def:cost:register.register-programs}; \cref{def:cost:register.register-runs};
 \cref{def:cost:register.register-input-runs};
 the fact that for all $x\in\N_0\cap\hsbrackets{0,10}$ it holds that
 $\mathsf{charge}\hsparen{x}=\mathbf1_{\hsbrackets{3,10}}\hsparen{x}$;
 \cref{set:cost:work.work-trace};
 \lref{arithmetic-oracles}; \lref{arithmetic-realization}; \lref{arithmetic-record};
 the fact that for all $P\in\mathfrak P$ with
 $\hsparen{\forall\,\omega\in\Omega\colon\#\operatorname{Run}\hsparen{P,\omega}=1}$ it holds that
 $P\in\programspace\hsparen{\Omega,\mathcal D,\coord{P}{5}}$;
 the fact that for all $z\in\R$ with $z\ge0$ it holds that $\hsabs{z}=z$;
 the fact that for all $z\in\R$ with $z<0$ it holds that $\hsabs{z}=-z$;
}{that there exists $\mathcal T\in\programspace\hsparen{\Omega,\mathcal D,2}$ which satisfies that
$\hsparen{\coord{\mathcal T}{3},\coord{\mathcal T}{4},\coord{\mathcal T}{6}}=\hsparen{12,21,\hsparen{11,12}}$,
that for all $\tau\in\hsclosedopen{0,\infty}$, $\omega\in\Omega$ it holds that
\begin{equation}\llabel{arithmetic-termination}
 \#\registerrun\hsparen{\mathcal T,\hsparen{\tau}\mathbin{\tupleconcat}0_{\R^{11}},\omega}=1,
\end{equation}
and that for all $\tau\in\hsclosedopen{0,\infty}$, $\omega\in\Omega$,
$\hsparen{n,\eta,v,\lambda,t}\in\registerrun\hsparen{\mathcal T,\hsparen{\tau}\mathbin{\tupleconcat}0_{\R^{11}},\omega}$ it holds that
\begin{equation}\llabel{arithmetic-output}
 \hsparen{\coord{v\hsparen{n}}{11},\coord{v\hsparen{n}}{12}}
 =\hsparen{\tau a\hsparen{\omega},\tau b\hsparen{\omega}}
 \quad\text{and}\quad
 \work\hsparen{\hsparen{\lambda\hsparen{0},\ldots,\lambda\hsparen{n-1}}}
 =\mathbf n\hsparen{\omega}\le17\le20\dott
\end{equation}}
\argument{\cref{def:cost:register.register-selection}; \lref{arithmetic-termination}; \lref{arithmetic-output};}{\lref{work}\dott}
\end{aproof}

\subsection{Coordinate secants and paired heat observations}
\label{sec:oracle:secants}

\begin{athm}{lemma}{lem:oracle:box-secants}
Let $d\in\N$, $a,b\in\hsparen{0,\infty}$, $L\in\hsclosedopen{0,\infty}$,
$f\in C\hsparen{\R^d,\R}$ satisfy $\lipconstant\hsparen{f}\le L$,
let $\hsparen{\Omega,\mathcal A,\Prob}$ be a probability space,
let $G\colon\Omega\to\R^d$ be a standard normal \RV,
let $W=\hsparen{W_1,\ldots,W_d}\colon\Omega\to\hsbrackets{-1,1}^d$ be a uniformly distributed \RV,
assume that $G$ and $W$ are independent,
for every $i\in\hsset{1,2,\ldots,d}$ let
$e_i=\hsparen{\mathbf1_{\hsset{i}}\hsparen{1},\ldots,\mathbf1_{\hsset{i}}\hsparen{d}}\in\R^d$,
let $\Psi=\hsparen{\Psi\hsparen{x}}_{x\in\R^d}\colon\R^d\to\R$ satisfy for all $x\in\R^d$ that
\begin{equation}\llabel{eq:oracle:box-primitive}
 \Psi\hsparen{x}=\E\hsbrackets{f\hsparen{x+aG+bW}},
\end{equation}
and let $U\colon\R^d\times\Omega\to\R$ and
$V=\hsparen{V_1,\ldots,V_d}\colon\R^d\times\Omega\to\R^d$
satisfy for all $x\in\R^d$, $i\in\hsset{1,2,\ldots,d}$ that
\begin{equation}\llabel{eq:oracle:box-value}
 U\hsparen{x}=\frac{f\hsparen{x+bW+aG}+f\hsparen{x+bW-aG}}{2}
\end{equation}
and
\begin{equation}\llabel{eq:oracle:box-observation}
 V_i\hsparen{x}=\frac{f\hsparen{x+aG+bW+b\hsparen{1-W_i}e_i}-f\hsparen{x+aG+bW-b\hsparen{1+W_i}e_i}}{2b}\ifnocf.
\end{equation}
\cfload[.]
Then
\begin{enumerate}[label=(\roman*)]
\item\llabel{smoothness} it holds that $\Psi\in C^\infty\hsparen{\R^d,\R}$ and $\lipconstant\hsparen{\Psi}\le L$,
\item\llabel{means} it holds for all $x\in\R^d$ that
$\E\hsbrackets{U\hsparen{x}}=\Psi\hsparen{x}$ and
$\E\hsbrackets{V\hsparen{x}}=\hsparen{\grad{\Psi}}\hsparen{x}$,
\item\llabel{moments} it holds for all $x\in\R^d$ that
$\E\hsbrackets{\hsabs{V\hsparen{x}}^2}\le L^2$,
\item\llabel{approximation} it holds that
$\supnorm{\Psi-f}_\infty\le\frac{L\sqrt{d\hsparen{3a^2+b^2}}}{\sqrt3}$,
\item\llabel{boundedness} it holds for all $x\in\R^d$ that
$\hsabs{U\hsparen{x}}\le\supnorm{f}_\infty$ and $\supnorm{\Psi}_\infty\le\supnorm{f}_\infty$,
\item\llabel{derivatives} it holds for all $\alpha\in\hsparen{\N_0}^d$ with $\supnorm{f}_\infty<\infty$ that
$\sup_{x\in\R^d}\hsabs{\hsparen{\partial^\alpha\Psi}\hsparen{x}}<\infty$, and
\item\llabel{modulus} for all $K\in\hsclosedopen{0,\infty}$ and all nondecreasing
$\varrho\colon\hsclosedopen{0,\infty}\to\hsclosedopen{0,\infty}$
with $f\in C^1\hsparen{\R^d,\R}$ and with the property that for all $x,y\in\R^d$ it holds that
$\hsabs{\hsparen{\grad{f}}\hsparen{x}-\hsparen{\grad{f}}\hsparen{y}}\le K\varrho\hsparen{\hsabs{x-y}}$
we have for all $x,y\in\R^d$ that
$\hsabs{U\hsparen{x}-U\hsparen{y}}\le L\hsabs{x-y}$ and
\begin{equation}\llabel{eq:oracle:box-shared-modulus}
 \max\hsset{\LpNorm{V\hsparen{x}-V\hsparen{y}}_{L^2\hsparen{\Prob;\R^d}},
 \hsabs{\hsparen{\grad{\Psi}}\hsparen{x}-\hsparen{\grad{\Psi}}\hsparen{y}}}
 \le K\varrho\hsparen{\hsabs{x-y}}\ifnocf.
\end{equation}
\end{enumerate}
\cfout
\end{athm}
\begin{aproof}
Throughout this proof let $\mathbf p=\hsparen{\mathbf p\hsparen{z}}_{z\in\R^d}\colon\R^d\to\R$ satisfy for all $z\in\R^d$ that
\begin{equation}\llabel{gaussian-density}
 \mathbf p\hsparen{z}=\frac{e^{-\hsabs{z}^2/(2a^2)}}{\hsparen{2\pi a^2}^{d/2}}\ifnocf.
\end{equation}
\cfload[.]
\startnewargseq
\argument{
 the assumption that $\lipconstant\hsparen{f}\le L$;
 the assumption that $G$ is a standard normal \RV;
 the assumption that $W$ is uniformly distributed;
 the assumption that $G$ and $W$ are independent;
}{that for all $z\in\R^d$ it holds that $\hsabs{f\hsparen{z}}\le\hsabs{f\hsparen{0}}+L\hsabs{z}$ and
\begin{equation}\llabel{growth-and-shift-moment}
 \E\hsbrackets{\hsabs{aG+bW}^2}=\frac{d\hsparen{3a^2+b^2}}{3}\dott
\end{equation}}
\argument{
 \lref{eq:oracle:box-primitive}; \lref{gaussian-density}; \lref{growth-and-shift-moment};
 the assumption that $G$ is a standard normal \RV;
 the assumption that $W$ is uniformly distributed;
 the assumption that $G$ and $W$ are independent;
 Fubini's theorem;
}{that for all $x\in\R^d$ it holds that
\begin{equation}\llabel{convolution}
 \Psi\hsparen{x}=\frac{1}{2^d}\int_{\hsbrackets{-1,1}^d}\int_{\R^d}
 f\hsparen{z}\mathbf p\hsparen{z-x-bu}\dd z\dd u\dott
\end{equation}}
\argument{
 \lref{growth-and-shift-moment}; \lref{convolution};
 the assumption that $\lipconstant\hsparen{f}\le L$;
 the fact that for all $\alpha\in\hsparen{\N_0}^d$ it holds that
 $\int_{\R^d}\hsparen{1+\hsabs{z}}\hsabs{\hsparen{\partial^\alpha\mathbf p}\hsparen{z}}\dd z<\infty$;
 the dominated convergence theorem;
 Jensen's inequality;
}{that $\Psi\in C^\infty\hsparen{\R^d,\R}$, $\lipconstant\hsparen{\Psi}\le L$, and
\begin{equation}\llabel{smoothing-bounds}
 \supnorm{\Psi-f}_\infty\le\frac{L\sqrt{d\hsparen{3a^2+b^2}}}{\sqrt3}\dott
\end{equation}}
\argument{\lref{smoothing-bounds};}{\lref{smoothness,approximation}\dott}
\startnewargseq
\argument{
 the assumption that $\lipconstant\hsparen{f}\le L$;
 Rademacher's theorem;
 Fubini's theorem;
}{that there exists measurable $\mathbf h=\hsparen{\mathbf h_1,\ldots,\mathbf h_d}\colon\R^d\to\R^d$
which satisfies that $\supnorm{\mathbf h}_\infty\le L$ and that for every smooth function with compact support
$\vartheta\colon\R^d\to\R$ and every $i\in\hsset{1,2,\ldots,d}$ it holds that
\begin{equation}\llabel{weak-gradient}
 \int_{\R^d}f\hsparen{z}\hsparen{\partial_i\vartheta}\hsparen{z}\dd z
 =-\int_{\R^d}\mathbf h_i\hsparen{z}\vartheta\hsparen{z}\dd z\dott
\end{equation}}
\startnewargseq
\argument{
 \lref{convolution}; \lref{weak-gradient};
 the fact that for all $\alpha\in\hsparen{\N_0}^d$ it holds that
 $\int_{\R^d}\hsparen{1+\hsabs{z}}\hsabs{\hsparen{\partial^\alpha\mathbf p}\hsparen{z}}\dd z<\infty$;
 the dominated convergence theorem;
 Fubini's theorem;
}{that for all $x\in\R^d$ it holds that
\begin{equation}\llabel{gradient-mean}
 \hsparen{\grad{\Psi}}\hsparen{x}=\E\hsbrackets{\mathbf h\hsparen{x+aG+bW}}\dott
\end{equation}}
\argument{
 \lref{eq:oracle:box-observation}; \lref{weak-gradient};
 the assumption that $W$ is uniformly distributed;
 the assumption that $G$ and $W$ are independent;
 the fact that for all $x\in\R^d$, $i\in\hsset{1,2,\ldots,d}$, $N\in\mathcal B\hsparen{\R^d}$
 with $\int_{\R^d}\mathbf1_N\hsparen{z}\dd z=0$ it holds that
 $\Prob\hsparen{x+aG+b\hsparen{W-W_i e_i}\in N}=0$;
 the fundamental theorem of calculus;
 Fubini's theorem;
 Jensen's inequality;
}{that for all $x\in\R^d$, $i\in\hsset{1,2,\ldots,d}$ it holds that
$\E\hsbrackets{V_i\hsparen{x}}=\E\hsbrackets{\mathbf h_i\hsparen{x+aG+bW}}$ and
\begin{equation}\llabel{eq:coordinate-moment}
 \E\hsbrackets{\hsabs{V_i\hsparen{x}}^2}
 \le\E\hsbrackets{\hsabs{\mathbf h_i\hsparen{x+aG+bW}}^2}\dott
\end{equation}}
\argument{
 \lref{eq:oracle:box-primitive}; \lref{eq:oracle:box-value}; \lref{weak-gradient};
 \lref{gradient-mean}; \lref{eq:coordinate-moment};
 the fact that $\hsparen{G,W}_*\hsparen{\Prob}=\hsparen{-G,W}_*\hsparen{\Prob}$;
}{that for all $x\in\R^d$ it holds that $\E\hsbrackets{U\hsparen{x}}=\Psi\hsparen{x}$,
$\E\hsbrackets{V\hsparen{x}}=\hsparen{\grad{\Psi}}\hsparen{x}$, and
\begin{equation}\llabel{vector-moment}
 \E\hsbrackets{\hsabs{V\hsparen{x}}^2}
 =\sum_{i=1}^d\E\hsbrackets{\hsabs{V_i\hsparen{x}}^2}
 \le\E\hsbrackets{\hsabs{\mathbf h\hsparen{x+aG+bW}}^2}\le L^2\dott
\end{equation}}
\argument{\lref{vector-moment};}{\lref{means,moments}\dott}
\startnewargseq
\argument{
 \lref{eq:oracle:box-primitive}; \lref{eq:oracle:box-value};
 the triangle inequality;
}{\lref{boundedness}\dott}
\startnewargseq
\argument{
 \lref{convolution};
 the fact that for all $\alpha\in\hsparen{\N_0}^d$ it holds that
 $\int_{\R^d}\hsabs{\hsparen{\partial^\alpha\mathbf p}\hsparen{z}}\dd z<\infty$;
 the dominated convergence theorem;
}{that for all $\alpha\in\hsparen{\N_0}^d$ with $\supnorm{f}_\infty<\infty$ it holds that
\begin{equation}\llabel{bounded-derivatives}
 \sup_{x\in\R^d}\hsabs{\hsparen{\partial^\alpha\Psi}\hsparen{x}}
 \le\supnorm{f}_\infty\int_{\R^d}\hsabs{\hsparen{\partial^\alpha\mathbf p}\hsparen{z}}\dd z<\infty\dott
\end{equation}}
\argument{\lref{bounded-derivatives};}{\lref{derivatives}\dott}
\startnewargseq
\argument{
 \lref{eq:oracle:box-value};
 the assumption that $\lipconstant\hsparen{f}\le L$;
 the triangle inequality;
}{that for all $x,y\in\R^d$ it holds that
\begin{equation}\llabel{value-increment}
 \hsabs{U\hsparen{x}-U\hsparen{y}}\le L\hsabs{x-y}\dott
\end{equation}}
\argument{
 \lref{eq:oracle:box-observation};
 the assumption that $W$ is uniformly distributed;
 the assumption that $G$ and $W$ are independent;
 the fundamental theorem of calculus;
 Jensen's inequality;
 Fubini's theorem;
}{that for all $x,y\in\R^d$ with $f\in C^1\hsparen{\R^d,\R}$ it holds that
\begin{equation}\llabel{eq:increment-moment}
 \E\hsbrackets{\hsabs{V\hsparen{x}-V\hsparen{y}}^2}
 \le\E\hsbrackets{\hsabs{\hsparen{\grad{f}}\hsparen{x+aG+bW}-\hsparen{\grad{f}}\hsparen{y+aG+bW}}^2}\dott
\end{equation}}
\argument{
 \lref{vector-moment}; \lref{value-increment}; \lref{eq:increment-moment};
 the fact that for all $K\in\hsclosedopen{0,\infty}$ and all nondecreasing
 $\varrho\colon\hsclosedopen{0,\infty}\to\hsclosedopen{0,\infty}$
 with $f\in C^1\hsparen{\R^d,\R}$ and with the property that for all $x,y\in\R^d$ it holds that
 $\hsabs{\hsparen{\grad{f}}\hsparen{x}-\hsparen{\grad{f}}\hsparen{y}}\le K\varrho\hsparen{\hsabs{x-y}}$
 we have for all $x,y,z\in\R^d$ that
 $\hsabs{\hsparen{\grad{f}}\hsparen{x+z}-\hsparen{\grad{f}}\hsparen{y+z}}\le K\varrho\hsparen{\hsabs{x-y}}$;
 Jensen's inequality;
}{\lref{modulus}\dott}
\end{aproof}

\begin{athm}{lemma}{lem:oracle:paired-heat}
Let $d,q\in\N$, $A\in\hsclosedopen{0,\infty}$,
let $\hsparen{\Omega,\mathcal F,\Prob}$ be a probability space,
let $\hsparen{X,\mathcal X}$ be a measurable space,
let $\xi\colon\Omega\to X$ be a \RV,
let $\eta \colon\Omega\to\R^d$ be a standard normal \RV,
assume that $\xi$ and $\eta $ are independent,
let $a\colon\R^d\times X\to\R^q$ be measurable,
let $k\colon\R^d\to\R^q$ satisfy for all $x\in\R^d$ that
\begin{equation}\llabel{eq:mean}
 \E\hsbrackets{a\hsparen{x,\xi}}=k\hsparen{x}
 \qquad\text{and}\qquad
 \LpNorm{a\hsparen{x,\xi}}_{L^2\hsparen{\Prob;\R^q}}\le A,
\end{equation}
and let
$f=\hsparen{f_t\hsparen{x}}_{\hsparen{t,x}\in\hsclosedopen{0,\infty}\times\R^d}
\colon\hsclosedopen{0,\infty}\times\R^d\times\Omega\to\R^q$
and
$g=\hsparen{g_t\hsparen{x,y}}_{\hsparen{t,x,y}\in\hsclosedopen{0,\infty}\times\R^d\times\R^d}
\colon\hsclosedopen{0,\infty}\times\R^d\times\R^d\times\Omega\to\R^q$
satisfy for all $t\in\hsclosedopen{0,\infty}$, $x,y\in\R^d$ that
\begin{equation}\llabel{eq:oracle:paired-heat}
 f_t\hsparen{x}
 =\frac{a\hsparen{x+\sqrt{2t}\eta ,\xi}+a\hsparen{x-\sqrt{2t}\eta ,\xi}}{2}
\end{equation}
and
\begin{equation}\llabel{eq:oracle:paired-heat-mark}
 g_t\hsparen{x,y}
 =\frac{\hsinner{y,\eta }}{2\sqrt2}
 \hsbrackets{a\hsparen{x+\sqrt{2t}\eta ,\xi}-a\hsparen{x-\sqrt{2t}\eta ,\xi}}\ifnocf.
\end{equation}
\cfload[.]
Then
\begin{enumerate}[label=(\roman*)]
\item\llabel{state} it holds for all $t\in\hsparen{0,\infty}$, $x\in\R^d$ that
\begin{equation}\llabel{eq:oracle:paired-state}
 \E\hsbrackets{f_t\hsparen{x}}=\hsparen{\heatP_tk}\hsparen{x}
 \qquad\text{and}\qquad
 \LpNorm{f_t\hsparen{x}}_{L^2\hsparen{\Prob;\R^q}}\le A,
\end{equation}
\item\llabel{mark} it holds for all $t\in\hsparen{0,\infty}$, $x,y\in\R^d$ that
\begin{equation}\llabel{eq:oracle:paired-mark}
 \E\hsbrackets{g_t\hsparen{x,y}}=\sqrt t\,\hsparen{\mathbb{D}_y\heatP_tk}\hsparen{x}
 \qquad\text{and}\qquad
 \LpNorm{g_t\hsparen{x,y}}_{L^2\hsparen{\Prob;\R^q}}\le\frac{A\hsabs{y}}{\sqrt2},
\end{equation}
\item\llabel{zero} it holds for all $x,y\in\R^d$ that
$f_0\hsparen{x}=a\hsparen{x,\xi}$ and $g_0\hsparen{x,y}=0$,
\item\llabel{measurability} it holds that $f$ and $g$ are measurable,
\item\llabel{linearity} it holds for all $t\in\hsclosedopen{0,\infty}$, $x\in\R^d$, $\omega\in\Omega$ that
$\R^d\ni y\mapsto g_t\hsparen{x,y,\omega}\in\R^q$ is linear, and
\item\llabel{variance} it holds for all $t\in\hsclosedopen{0,\infty}$, $x,y\in\R^d$ that
\begin{equation}\llabel{eq:variance}
 \begin{gathered}
 \textstyle\E\hsbrackets{\hsabs{f_t\hsparen{x}-\E\hsbrackets{f_t\hsparen{x}}}^2}
 \le\E\hsbrackets{\hsabs{a\hsparen{x+\sqrt{2t}\eta ,\xi}-\E\hsbrackets{f_t\hsparen{x}}}^2}\\
 \text{and}\quad\textstyle 
 \E\hsbrackets{\hsabs{g_t\hsparen{x,y}-\E\hsbrackets{g_t\hsparen{x,y}}}^2}
 \le\E\hsbrackets[\big]{\hsabs[\big]{\frac{\hsinner{y,\eta }}{\sqrt2}a\hsparen{x+\sqrt{2t}\eta ,\xi}
 -\E\hsbrackets{g_t\hsparen{x,y}}}^2}\ifnocf.
 \end{gathered}
\end{equation}
\end{enumerate}
\cfadd{def:rec:directional}
\cfout[.]
\end{athm}
\begin{aproof}
\startnewargseq
\argument{
 \lref{eq:mean};
 the assumption that $a$ is measurable;
 the assumption that $\xi$ is a \RV;
 Fubini's theorem;
 Jensen's inequality;
}{that $k$ is measurable and that
\begin{equation}\llabel{mean-bound}
 \supnorm{k}_\infty\le A\dott
\end{equation}}
\argument{
 \cref{def:analytic:heat-h.kernel}; \lref{mean-bound};
 the fact that $k$ is measurable;
 the assumption that $\eta $ is a standard normal \RV;
 the change of variables formula;
 the dominated convergence theorem;
}{that for all $t\in\hsparen{0,\infty}$ it holds that $\heatP_tk\in C^\infty\hsparen{\R^d,\R^q}$
and that for all $t\in\hsparen{0,\infty}$, $x,y\in\R^d$ it holds that
\begin{equation}\llabel{heat-means}
 \hsparen{\heatP_tk}\hsparen{x}=\E\hsbrackets{k\hsparen{x+\sqrt{2t}\eta }}
 \qquad\text{and}\qquad
 \sqrt t\,\hsparen{\mathbb{D}_y\heatP_tk}\hsparen{x}
 =\frac{\E\hsbrackets{\hsinner{y,\eta }k\hsparen{x+\sqrt{2t}\eta }}}{\sqrt2}\dott
\end{equation}}
\argument{
 \lref{eq:mean};
 the assumption that $\eta $ is a standard normal \RV;
 the assumption that $\xi$ and $\eta $ are independent;
 the fact that for all $y\in\R^d$ it holds that $\E\hsbrackets{\hsinner{y,\eta }^2}=\hsabs{y}^2$;
 Fubini's theorem;
}{that for all $t\in\hsclosedopen{0,\infty}$, $x,y\in\R^d$ it holds that
$\E\hsbrackets{a\hsparen{x+\sqrt{2t}\eta ,\xi}}
=\E\hsbrackets{k\hsparen{x+\sqrt{2t}\eta }}$ and
\begin{equation}\llabel{shifted-means}
 \E\hsbrackets{\hsinner{y,\eta }a\hsparen{x+\sqrt{2t}\eta ,\xi}}
 =\E\hsbrackets{\hsinner{y,\eta }k\hsparen{x+\sqrt{2t}\eta }}\dott
\end{equation}}
\argument{
 \lref{eq:mean};
 the assumption that $\eta $ is a standard normal \RV;
 the assumption that $\xi$ and $\eta $ are independent;
 the fact that for all $y\in\R^d$ it holds that $\E\hsbrackets{\hsinner{y,\eta }^2}=\hsabs{y}^2$;
 Fubini's theorem;
}{that for all $t\in\hsclosedopen{0,\infty}$, $x,y\in\R^d$ it holds that
\begin{equation}\llabel{shifted-moments}
 \E\hsbrackets{\hsabs{a\hsparen{x+\sqrt{2t}\eta ,\xi}}^2}\le A^2
 \quad\text{and}\quad
 \E\hsbrackets{\hsinner{y,\eta }^2\hsabs{a\hsparen{x+\sqrt{2t}\eta ,\xi}}^2}\le A^2\hsabs{y}^2\dott
\end{equation}}
\argument{
 \lref{eq:oracle:paired-heat}; \lref{eq:oracle:paired-heat-mark};
 \lref{heat-means}; \lref{shifted-means}; \lref{shifted-moments};
 the fact that $\hsparen{\eta ,\xi}_*\hsparen{\Prob}=\hsparen{-\eta ,\xi}_*\hsparen{\Prob}$;
 the triangle inequality;
}{\lref{state,mark}\dott}
\startnewargseq
\argument{
 \lref{eq:oracle:paired-heat}; \lref{eq:oracle:paired-heat-mark};
}{\lref{zero}\dott}
\startnewargseq
\argument{
 \lref{eq:oracle:paired-heat}; \lref{eq:oracle:paired-heat-mark};
 the assumption that $a$ is measurable;
 the assumption that $\xi$ and $\eta $ are \RVs;
 the fact that $\hsclosedopen{0,\infty}\ni t\mapsto\sqrt{2t}\in\R$ is continuous;
}{\lref{measurability}\dott}
\startnewargseq
\argument{
 \lref{eq:oracle:paired-heat-mark};
}{\lref{linearity}\dott}
\startnewargseq
\argument{
 \lref{eq:oracle:paired-heat}; \lref{eq:oracle:paired-heat-mark}; \lref{shifted-moments};
 the fact that $\hsparen{\eta ,\xi}_*\hsparen{\Prob}=\hsparen{-\eta ,\xi}_*\hsparen{\Prob}$;
 Jensen's inequality;
}{\lref{variance}\dott}
\end{aproof}

\begin{athm}{proposition}{prop:oracle:derivative-modules}
Assume \cref{set:cost:work}, let $d\in\N$, $T\in\hsparen{0,\infty}$, $\xi\in\hsset{0,1}$,
$L\in\hsclosedopen{d+1,\infty}$, $A\in\hsclosedopen{1,\infty}$,
let $\hsparen{\Omega,\mathcal S,\Prob}$ be a probability space,
let $\eta\colon\Omega\to\R^d$ be a standard normal \RV,
let $\varphi=\hsparen{\varphi\hsparen{x}}_{x\in\R^d}\in C^1\hsparen{\R^d,\R}$,
let $a\colon\R^d\to\R^{d+1}$ satisfy for all $x\in\R^d$ that
\begin{equation}\llabel{initial-observation}
 a\hsparen{x}=\hsparen{\varphi\hsparen{x},\hsparen{\grad{\varphi}}\hsparen{x}}
 \qquad\text{and}\qquad \hsabs{a\hsparen{x}}\le A,
\end{equation}
let $\Phi=\hsparen{\Phi\hsparen{t,x,\hsparen{y,p}}}_{\hsparen{t,x,y,p}\in\hsbrackets{0,T}\times\R^d\times\R\times\R^d}
\in C\hsparen{\hsbrackets{0,T}\times\R^d\times\R^{d+1},\R}$,
assume for all $t\in\hsbrackets{0,T}$ that $\Phi\hsparen{t,\cdot,\cdot}\in C^1\hsparen{\R^{2d+1},\R}$,
let $\mathfrak C\colon\R^{d+1}\to\R^{d+1}$ be measurable,
let $H\colon\hsbrackets{0,T}\times\R^d\times\R^{d+1}\to\R^{2d+1}$ satisfy for all
$t\in\hsbrackets{0,T}$, $x\in\R^d$, $z\in\R^{d+1}$, $w=\hsparen{w_1,w_2}\in\R\times\R^d$
with $w=\mathfrak C\hsparen{z}$ that
\begin{equation}\llabel{coefficient}
 \begin{aligned}
 H\hsparen{t,x,z}={}&\hsparen{\grad[p]{\Phi}}\hsparen{t,x,w}
 \mathbin{\tupleconcat}\hsparen{\Phi\hsparen{t,x,w}-\hsparen{1-\xi}\hsinner{\hsparen{\grad[p]{\Phi}}\hsparen{t,x,w},w_2}}\\
 &\mathbin{\tupleconcat}\hsparen{\hsparen{\grad[x]{\Phi}}\hsparen{t,x,w}
 +\hsparen{\partial_y\Phi}\hsparen{t,x,w}w_2},
 \end{aligned}
\end{equation}
let $p_0,p_1,p_2\in\mathsf{Procedure}$, $\alpha\in\mathsf{Oracle}_{p_0}$ satisfy
$\mathsf{Input}_{p_0}=\R^d$, $\mathsf{Input}_{p_2}=\R^{d+1}$,
$\mathsf{Input}_{p_1}
 =\hsset{\hsparen{t}\mathbin{\tupleconcat}x\mathbin{\tupleconcat}z\colon
 \hsparen{t,x,z}\in\hsbrackets{0,T}\times\R^d\times\R^{d+1}}$,
$\hsparen{\mathsf{Seed}_{p_0},\mathsf{Seed}_{p_1}}=\hsparen{\Omega,\Omega}$,
$\hsparen{\mathsf{Dim}_{p_0},\mathsf{OutDim}_{p_0}}=\hsparen{d,d+1}$,
$\hsparen{\mathsf{Dim}_{p_1},\mathsf{OutDim}_{p_1}}=\hsparen{2d+2,2d+2}$,
$\hsparen{\mathsf{Dim}_{p_2},\mathsf{OutDim}_{p_2}}=\hsparen{d+1,d+1}$,
$\hsparen{\mathsf{Seed}_{p_2},\mathsf{Oracle}_{p_2},\mathsf{Data}_{p_2}}
 =\hsparen{\mathsf{Seed}_{p_1},\mathsf{Oracle}_{p_1},\mathsf{Data}_{p_1}}$,
and
\begin{equation}\llabel{normal-oracle}
 \hsparen{\mathsf{arity}_{\hsparen{p_0,\alpha}},\mathsf{width}_{\hsparen{p_0,\alpha}},
 \mathsf{domain}_{\hsparen{p_0,\alpha}}}=\hsparen{0,d,\hsset{\varnothing}},
\end{equation}
assume for all $\omega\in\Omega$ that
\begin{equation}\llabel{normal-evaluation}
 \mathsf{value}_{\hsparen{p_0,\alpha}}\hsparen{\omega,\varnothing}=\eta\hsparen{\omega}
 \qquad\text{and}\qquad
 \mathsf{tariff}_{\hsparen{p_0,\alpha}}\hsparen{\omega,\varnothing}=d,
\end{equation}
assume for all $t\in\hsbrackets{0,T}$, $x\in\R^d$, $z\in\R^{d+1}$, $\omega\in\Omega$ that
$\mathsf{Result}_{p_0}\hsparen{x,\omega}=a\hsparen{x}$,
$\mathsf{Result}_{p_2}\hsparen{z,\omega}=\mathfrak C\hsparen{z}$,
\begin{equation}\llabel{supplied-results}
 \mathsf{Result}_{p_1}\hsparen{\hsparen{t}\mathbin{\tupleconcat}x\mathbin{\tupleconcat}z,\omega}
 =\hsparen{\Phi\hsparen{t,x,z}}\mathbin{\tupleconcat}\hsparen{\grad[x]{\Phi}}\hsparen{t,x,z}
 \mathbin{\tupleconcat}\hsparen{\hsparen{\partial_y\Phi}\hsparen{t,x,z}}
 \mathbin{\tupleconcat}\hsparen{\grad[p]{\Phi}}\hsparen{t,x,z},
\end{equation}
and
\begin{equation}\llabel{derivative-work}
 \begin{split}
 \max\Bigl\{&\work\hsparen{\hsparen{-1,\hsparen{p_0,x,\omega}}},
 \work\hsparen{\hsparen{-1,\hsparen{p_1,\hsparen{t}\mathbin{\tupleconcat}x\mathbin{\tupleconcat}z,\omega}}},
 \work\hsparen{\hsparen{-1,\hsparen{p_2,z,\omega}}}\Bigr\}\le L,
 \end{split}
\end{equation}
and let $f=\hsparen{f_s\hsparen{x}}_{\hsparen{s,x}\in\hsclosedopen{0,\infty}\times\R^d}\colon\hsclosedopen{0,\infty}\times\R^d\times\Omega\to\R^{d+1}$ and
$g=\hsparen{g_s\hsparen{x,y}}_{\hsparen{s,x,y}\in\hsclosedopen{0,\infty}\times\R^{2d}}\colon\hsclosedopen{0,\infty}\times\R^{2d}\times\Omega\to\R^{d+1}$ satisfy for all
$s\in\hsclosedopen{0,\infty}$, $x,y\in\R^d$ that
\begin{equation}\llabel{heat-observations}
 f_s\hsparen{x}=\frac{a\hsparen{x+s\eta}+a\hsparen{x-s\eta}}{2}
 \qquad\text{and}\qquad
 g_s\hsparen{x,y}=\frac{\hsinner{y,\eta}}{2\sqrt2}
 \hsbrackets{a\hsparen{x+s\eta}-a\hsparen{x-s\eta}}\ifnocf.
\end{equation}
\cfload[.]
Then
\begin{enumerate}[label=(\roman*)]
\item\llabel{measurability} it holds that $a$, $H$, $f$, and $g$ are measurable,
\item\llabel{zero} it holds for all $x,y\in\R^d$ that $f_0\hsparen{x}=a\hsparen{x}$ and $g_0\hsparen{x,y}=0$,
\item\llabel{linearity} it holds for all $s\in\hsclosedopen{0,\infty}$, $x\in\R^d$, $\omega\in\Omega$ that
$g_s\hsparen{x,\cdot,\omega}$ is linear,
\item\llabel{observations} it holds for all $t\in\hsopenclosed{0,T}$, $x,y\in\R^d$ that
\begin{equation}\llabel{heat-mark}
 \E\hsbrackets{g_{\sqrt{2t}}\hsparen{x,y}}
 =\sqrt t\hsparen{\hsparen{\mathbb{D}_y\heatP_t\varphi}\hsparen{x},\hsparen{\mathbb{D}_y\heatP_t\grad{\varphi}}\hsparen{x}},
 \quad
 \LpNorm{g_{\sqrt{2t}}\hsparen{x,y}}_{L^2\hsparen{\Prob;\R^{d+1}}}\le2^{-1/2}A\hsabs{y},
\end{equation}
\begin{equation}\llabel{heat-interface}
 \E\hsbrackets{f_{\sqrt{2t}}\hsparen{x}}
 =\hsparen{\hsparen{\heatP_t\varphi}\hsparen{x},\hsparen{\heatP_t\grad{\varphi}}\hsparen{x}},
 \qquad\text{and}\qquad \LpNorm{f_{\sqrt{2t}}\hsparen{x}}_{L^2\hsparen{\Prob;\R^{d+1}}}\le A,
\end{equation}
and
\item\llabel{heat-work}\llabel{work} there exist $\mathbf q_0,\mathbf q_1,\mathbf q_2\in\mathsf{Procedure}$ with
$\mathsf{Input}_{\mathbf q_0}=\hsset{\hsparen{s}\mathbin{\tupleconcat}x\colon
\hsparen{s,x}\in\hsclosedopen{0,\infty}\times\R^d}$,
$\mathsf{Input}_{\mathbf q_1}=\hsset{\hsparen{s}\mathbin{\tupleconcat}x\mathbin{\tupleconcat}y\colon
\hsparen{s,x,y}\in\hsclosedopen{0,\infty}\times\R^d\times\R^d}$,
$\mathsf{Input}_{\mathbf q_2}=\mathsf{Input}_{p_1}$,
$\hsparen{\mathsf{Dim}_{\mathbf q_0},\mathsf{OutDim}_{\mathbf q_0}}=\hsparen{d+1,d+1}$,
$\hsparen{\mathsf{Dim}_{\mathbf q_1},\mathsf{OutDim}_{\mathbf q_1}}=\hsparen{2d+1,d+1}$,
$\hsparen{\mathsf{Dim}_{\mathbf q_2},\mathsf{OutDim}_{\mathbf q_2}}=\hsparen{2d+2,2d+1}$,
$\hsparen{\mathsf{Seed}_{\mathbf q_0},\mathsf{Oracle}_{\mathbf q_0},\mathsf{Data}_{\mathbf q_0}}
=\hsparen{\mathsf{Seed}_{\mathbf q_1},\mathsf{Oracle}_{\mathbf q_1},\mathsf{Data}_{\mathbf q_1}}
=\hsparen{\mathsf{Seed}_{p_0},\mathsf{Oracle}_{p_0},\mathsf{Data}_{p_0}}$,
and
$\hsparen{\mathsf{Seed}_{\mathbf q_2},\mathsf{Oracle}_{\mathbf q_2},\mathsf{Data}_{\mathbf q_2}}
=\hsparen{\mathsf{Seed}_{p_1},\mathsf{Oracle}_{p_1},\mathsf{Data}_{p_1}}$
such that for all $s\in\hsclosedopen{0,\infty}$, $t\in\hsbrackets{0,T}$,
$x,y\in\R^d$, $z\in\R^{d+1}$, $\omega\in\Omega$ it holds that
$\mathsf{Result}_{\mathbf q_0}\hsparen{\hsparen{s}\mathbin{\tupleconcat}x,\omega}=f_s\hsparen{x,\omega}$,
$\mathsf{Result}_{\mathbf q_1}\hsparen{\hsparen{s}\mathbin{\tupleconcat}x\mathbin{\tupleconcat}y,\omega}=g_s\hsparen{x,y,\omega}$,
$\mathsf{Result}_{\mathbf q_2}\hsparen{\hsparen{t}\mathbin{\tupleconcat}x\mathbin{\tupleconcat}z,\omega}=H\hsparen{t,x,z}$,
and
\begin{equation}\llabel{procedure-work}
 \begin{split}
 \max\bigl\{&\work\hsparen{\hsparen{-1,\hsparen{\mathbf q_0,\hsparen{s}\mathbin{\tupleconcat}x,\omega}}},
 \work\hsparen{\hsparen{-1,\hsparen{\mathbf q_1,\hsparen{s}\mathbin{\tupleconcat}x\mathbin{\tupleconcat}y,\omega}}},\\
 &\work\hsparen{\hsparen{-1,\hsparen{\mathbf q_2,\hsparen{t}\mathbin{\tupleconcat}x\mathbin{\tupleconcat}z,\omega}}}\bigr\}
 \le10L.
 \end{split}
\end{equation}
\end{enumerate}
\cfout
\end{athm}
\begin{aproof}
\cfadd{def:rec:directional}
\argument{
 the assumption that for all $t\in\hsbrackets{0,T}$ it holds that $\Phi\hsparen{t,\cdot,\cdot}\in C^1\hsparen{\R^{2d+1},\R}$;
}{that for all $t\in\hsbrackets{0,T}$, $x,u\in\R^d$, $z,v\in\R^{d+1}$ it holds that
\begin{equation}\llabel{directional-quotient}
 \hsparen{\mathbb{D}_{\hsparen{u,v}}\hsparen{\Phi\hsparen{t,\cdot,\cdot}}}\hsparen{x,z}
 =\lim_{\N\ni n\to\infty}n\hsbrackets{\Phi\hsparen{t,x+n^{-1}u,z+n^{-1}v}-\Phi\hsparen{t,x,z}}\dott
\end{equation}}
\argument{
 \lref{initial-observation}; \lref{coefficient}; \lref{heat-observations}; \lref{directional-quotient};
 the assumption that $\varphi\in C^1\hsparen{\R^d,\R}$;
 the assumption that $\Phi\in C\hsparen{\hsbrackets{0,T}\times\R^d\times\R^{d+1},\R}$;
 the assumption that $\mathfrak C$ is measurable;
 the assumption that $\eta$ is a \RV;
}{\lref{measurability}\dott}
\startnewargseq
\argument{\lref{heat-observations};}{\lref{zero,linearity}\dott}
\startnewargseq
\argument{
 \lref{initial-observation}; \lref{heat-observations}; the triangle inequality;
}{that for all $s\in\hsclosedopen{0,\infty}$, $x,y\in\R^d$, $\omega\in\Omega$ it holds that
\begin{equation}\llabel{sample-bounds}
 \hsabs{f_s\hsparen{x,\omega}}\le A
 \qquad\text{and}\qquad
 \hsabs{g_s\hsparen{x,y,\omega}}\le\frac{A\hsabs{\hsinner{y,\eta\hsparen{\omega}}}}{\sqrt2}\dott
\end{equation}}
\argument{
 \lref{initial-observation}; \lref{heat-observations}; \lref{measurability};
 the assumption that $\eta$ is a standard normal \RV;
 the fact that $\hsparen{-\eta}_*\hsparen{\Prob}=\eta_*\hsparen{\Prob}$;
}{that for all $s\in\hsclosedopen{0,\infty}$, $x,y\in\R^d$ it holds that
\begin{equation}\llabel{reflected-means}
 \E\hsbrackets{f_s\hsparen{x}}=\E\hsbrackets{a\hsparen{x+s\eta}}
 \quad\text{and}\quad
 \sqrt2\,\E\hsbrackets{g_s\hsparen{x,y}}=\E\hsbrackets{\hsinner{y,\eta}a\hsparen{x+s\eta}}\dott
\end{equation}}
\argument{
 \lref{initial-observation}; \lref{measurability}; \lref{sample-bounds}; \lref{reflected-means};
 the assumption that $\eta$ is a standard normal \RV;
 the fact that for all $y\in\R^d$ it holds that $\E\hsbrackets{\hsinner{y,\eta}^2}=\hsabs{y}^2$;
 \cref{lem:analytic:heat-h.gaussian,lem:analytic:heat-h.score} in \cref{lem:analytic:heat-h}
 (applied for every $i\in\hsset{1,2,\ldots,d+1}$ with
 $d\curvearrowleft d$, $T\curvearrowleft T$,
 $\hsparen{\Omega,\mathcal F,\Prob}\curvearrowleft\hsparen{\Omega,\mathcal S,\Prob}$,
 $G\curvearrowleft\eta$, $h\curvearrowleft\hsparen{\R^d\ni x\mapsto\coord{a\hsparen{x}}{i}\in\R}$,
 $k\curvearrowleft\hsparen{\hsopenclosed{0,T}\times\R^d\ni\hsparen{t,x}\mapsto0\in\R}$,
 $m\curvearrowleft\hsparen{\hsopenclosed{0,T}\ni t\mapsto0\in\R}$ in the notation of \cref{lem:analytic:heat-h});
}{\lref{observations}\dott}
\startnewargseq
\argument{
 \cref{set:cost:work.finite-execution}; \cref{set:cost:work.infinite-execution};
 \cref{set:cost:work.work-trace}; \cref{set:cost:work.evaluation-work};
 \lref{normal-oracle}; \lref{derivative-work};
}{that for all $p\in\hsset{p_0,p_1,p_2}$, $u\in\mathsf{Input}_p$, $\omega\in\Omega$ there exists $n\in\N_0$ such that
$\mathsf{length}_p\hsparen{u,\omega}=n$ and
\begin{equation}\llabel{supplied-executions}
 \sum_{j=0}^{n-1}\mathsf{fee}_p\hsparen{u,\omega,j}
 =\work\hsparen{\hsparen{-1,\hsparen{p,u,\omega}}}\le L\dott
\end{equation}}
\argument{
 \lref{normal-evaluation}; \lref{supplied-results}; \lref{heat-observations};
}{that for all $s\in\hsclosedopen{0,\infty}$, $x,y,e,h\in\R^d$, $u,v\in\R^{d+1}$, $\omega\in\Omega$
with $e=\mathsf{value}_{\hsparen{p_0,\alpha}}\hsparen{\omega,\varnothing}$, $h=se$,
$u=\mathsf{Result}_{p_0}\hsparen{x+h,\omega}$, and $v=\mathsf{Result}_{p_0}\hsparen{x-h,\omega}$ it holds that
\begin{equation}\llabel{heat-program-outputs}
 f_s\hsparen{x,\omega}=\frac{u+v}{2}
 \qquad\text{and}\qquad
 g_s\hsparen{x,y,\omega}=\frac{\hsinner{y,e}}{2\sqrt2}\hsparen{u-v}\dott
\end{equation}}
\argument{
 \lref{coefficient}; \lref{supplied-results};
}{that for all $t\in\hsbrackets{0,T}$, $x,u,v\in\R^d$, $y\in\R^{d+1}$, $z=\hsparen{z_1,z_2}\in\R\times\R^d$, $b,c\in\R$, $\omega\in\Omega$
with $z=\mathsf{Result}_{p_2}\hsparen{y,\omega}$ and
$\hsparen{b}\mathbin{\tupleconcat}u\mathbin{\tupleconcat}\hsparen{c}\mathbin{\tupleconcat}v
=\mathsf{Result}_{p_1}\hsparen{\hsparen{t}\mathbin{\tupleconcat}x\mathbin{\tupleconcat}z,\omega}$
it holds that
\begin{equation}\llabel{coefficient-program-output}
 H\hsparen{t,x,y}=v\mathbin{\tupleconcat}\hsparen{b-\hsparen{1-\xi}\hsinner{v,z_2}}\mathbin{\tupleconcat}\hsparen{u+cz_2}\dott
\end{equation}}
\argument{
 \cref{def:cost:register.register-instructions}; \cref{def:cost:register.register-transition};
 \cref{def:cost:register.register-input-runs};
 \cref{set:cost:work.input-loading}; \cref{set:cost:work.register-transition};
 \cref{set:cost:work.step-recursion}; \cref{set:cost:work.finite-execution};
 \cref{set:cost:work.admissible-program}; \cref{set:cost:work.program-availability};
 \cref{set:cost:work.work-trace}; \cref{set:cost:work.evaluation-work};
 \lref{normal-oracle}; \lref{normal-evaluation}; \lref{supplied-executions};
 \lref{heat-program-outputs}; \lref{coefficient-program-output};
 the assumption that $L\ge d+1$;
 the fact that
 \begin{equation}\llabel{instruction-bounds}
  2L+\max\hsset{d+3d+2(d+1),\,d+3d+(2d-1)+1+2(d+1),\,(2d-1)+2+2d}
  =2L+8d+2\le10L
 \end{equation};
}{\lref{work}\dott}
\end{aproof}

\begin{athm}{lemma}{rem:oracle:derivative-bounds}
\setlength{\emergencystretch}{6em}
Let $T,R\in\hsparen{0,\infty}$, $d\in\N$, $B,L,K\in\hsclosedopen{0,\infty}$, $\xi\in\hsset{0,1}$,
$\Phi=\hsparen{\Phi\hsparen{t,x,\hsparen{y,p}}}_{\hsparen{t,x,y,p}\in\hsbrackets{0,T}\times\R^d\times\R\times\R^d}
\in C\hsparen{\hsbrackets{0,T}\times\R^d\times\R^{d+1},\R}$ satisfy for all $t\in\hsbrackets{0,T}$ that
$\Phi\hsparen{t,\cdot,\cdot}\in C^1\hsparen{\R^{2d+1},\R}$,
let $J_1\in C\hsparen{\hsbrackets{0,T}\times\R^d\times\R^{d+1},\R}$,
$J_2,J_3\in C\hsparen{\hsbrackets{0,T}\times\R^d\times\R^{d+1},\R^d}$ satisfy
$J_1=\partial_y\Phi$, $J_2=\grad[p]{\Phi}$, and $J_3=\grad[x]{\Phi}$,
assume for all $i\in\hsset{1,2,3}$, $t\in\hsbrackets{0,T}$, $x\in\R^d$, $w,v\in\R^{d+1}$
with $\max\hsset{\hsabs{w},\hsabs{v}}\le2R$ that $\hsabs{\Phi\hsparen{t,x,w}}\le B$,
$\hsabs{J_i\hsparen{t,x,w}}\le L$, and
\begin{equation}\llabel{local-bounds}
 \hsabs{J_i\hsparen{t,x,w}-J_i\hsparen{t,x,v}}\le K\hsabs{w-v},
\end{equation}
let $\mathfrak C\colon\R^{d+1}\to\R^{d+1}$ satisfy
$\lipconstant\hsparen{\mathfrak C}\le3$ and $\supnorm{\mathfrak C}_\infty\le2R$,
and let $H\colon\hsbrackets{0,T}\times\R^d\times\R^{d+1}\to\R^d\times\R^{d+1}$ satisfy for all
$t\in\hsbrackets{0,T}$, $x\in\R^d$, $z\in\R^{d+1}$, $w=\hsparen{w_1,w_2}\in\R\times\R^d$
with $w=\mathfrak C\hsparen{z}$ that
\begin{equation}\llabel{coefficient}
 H\hsparen{t,x,z}=\hsparen[\big]{J_2\hsparen{t,x,w},
 \hsparen[\big]{\Phi\hsparen{t,x,w}-\hsparen{1-\xi}\hsinner{J_2\hsparen{t,x,w},w_2},
 J_3\hsparen{t,x,w}+J_1\hsparen{t,x,w}w_2}}\ifnocf.
\end{equation}
\cfload[.]
Then
\begin{enumerate}[label=(\roman*)]
\item\llabel{amplitude} it holds that $\supnorm{H}_\infty\le B+\hsbrackets{2+2R\hsparen{2-\xi}}L$ and
\item\llabel{lipschitz} it holds that
$\sup_{t\in\hsbrackets{0,T},\,x\in\R^d}\lipconstant\hsparen{H\hsparen{t,x,\cdot}}
\le3\hsparen{\hsparen{3-\xi}L+\hsbrackets{2+2R\hsparen{2-\xi}}K}$.
\end{enumerate}
\cfout
\end{athm}
\begin{aproof}
\argument{
 \lref{local-bounds}; \lref{coefficient};
 the assumption that $\supnorm{\mathfrak C}_\infty\le2R$;
 the Cauchy--Schwarz inequality; the triangle inequality;
}{\cref{rem:oracle:derivative-bounds.amplitude}\dott}
\startnewargseq
\argument{
 \lref{local-bounds};
 the assumption that $J_1=\partial_y\Phi$;
 the assumption that $J_2=\grad[p]{\Phi}$;
 the assumption that for all $t\in\hsbrackets{0,T}$ it holds that $\Phi\hsparen{t,\cdot,\cdot}\in C^1\hsparen{\R^{2d+1},\R}$;
 the mean value theorem; the Cauchy--Schwarz inequality;
}{that for all $t\in\hsbrackets{0,T}$, $x\in\R^d$, $w=\hsparen{w_1,w_2}$, $v=\hsparen{v_1,v_2}\in\R\times\R^d$
with $\max\hsset{\hsabs{w},\hsabs{v}}\le2R$ it holds that
$\hsabs{\Phi\hsparen{t,x,w}-\Phi\hsparen{t,x,v}}\le\sqrt2\,L\hsabs{w-v}$ and
\begin{equation}\llabel{paired-difference}
 \hsabs[\big]{\hsparen{\Phi\hsparen{t,x,w}-\Phi\hsparen{t,x,v},J_1\hsparen{t,x,v}\hsparen{w_2-v_2}}}
 \le\hsparen[\big]{2L^2\hsabs{w-v}^2+L^2\hsabs{w_2-v_2}^2}^{1/2}\le\sqrt3\,L\hsabs{w-v}\dott
\end{equation}}
\argument{
 \lref{local-bounds}; \lref{coefficient}; \lref{paired-difference};
 the assumption that $\lipconstant\hsparen{\mathfrak C}\le3$;
 the assumption that $\supnorm{\mathfrak C}_\infty\le2R$;
 the fact that for all $a,b,p,q\in\R^d$ it holds that
 $\hsinner{a,p}-\hsinner{b,q}=\hsinner{a-b,p}+\hsinner{b,p-q}$;
 the fact that for all $a,b\in\R$, $p,q\in\R^d$ it holds that $ap-bq=\hsparen{a-b}p+b\hsparen{p-q}$;
 the Cauchy--Schwarz inequality; the triangle inequality;
}{that for all $t\in\hsbrackets{0,T}$, $x\in\R^d$, $z,u\in\R^{d+1}$ it holds that
\begin{equation}\llabel{clamped-difference}
 \begin{aligned}
 \hsabs{H\hsparen{t,x,z}-H\hsparen{t,x,u}}
 &\le\hsparen[\big]{\hsparen{\sqrt3+1-\xi}L+\hsbrackets{2+2R\hsparen{2-\xi}}K}
 \hsabs{\mathfrak C\hsparen{z}-\mathfrak C\hsparen{u}}\\
 &\le3\hsparen[\big]{\hsparen{3-\xi}L+\hsbrackets{2+2R\hsparen{2-\xi}}K}\hsabs{z-u}\dott
 \end{aligned}
\end{equation}}
\argument{\lref{clamped-difference};}{\cref{rem:oracle:derivative-bounds.lipschitz}\dott}
\end{aproof}

\begin{athm}{proposition}{prop:oracle:secant-modules}
Assume \cref{set:cost:work}, let $d\in\N$, $R\in\hsparen{0,\infty}$, $\delta_0,\delta_1\in\hsopenclosed{0,1}$, $\iota\in\hsset{0,1}$,
$L_0,L_1,L_2,L_3,L_4\in\hsclosedopen{0,\infty}$,
$f_0\in C\hsparen{\R^d,\R}$, $f_1\in C^1\hsparen{\R^{d+1},\R}$ satisfy
$\supnorm{f_0}_\infty\le L_3$, $\lipconstant\hsparen{f_0}\le L_4$, $\supnorm{f_1}_\infty\le L_0$, $\lipconstant\hsparen{f_1}\le L_1$, and
$\lipconstant\hsparen{\grad{f_1}}\le L_2$, let $\mathbf C\colon\R^{d+1}\to\R^{d+1}$ satisfy
$\lipconstant\hsparen{\mathbf C}\le1$ and $\supnorm{\mathbf C}_\infty\le2R$,
let $\hsparen{\Omega,\mathcal S,\Prob}$ be a probability space,
for every $j\in\hsset{0,1}$ let $\xi_j\colon\Omega\to\R^{d+j}$ be a standard normal \RV\
and let $W_j=\hsparen{W_{j,1},\ldots,W_{j,d+j}}\colon\Omega\to\hsbrackets{-1,1}^{d+j}$ be a uniformly distributed \RV,
let $\eta\colon\Omega\to\R^d$ be a standard normal \RV, assume for all $j\in\hsset{0,1}$ that $\xi_j$ and $W_j$ are independent,
assume that $\eta$ and $\hsparen{\xi_0,W_0}$ are independent,
for every $j\in\hsset{0,1}$ let $\Psi_j=\hsparen{\Psi_j\hsparen{x}}_{x\in\R^{d+j}}\colon\R^{d+j}\to\R$ satisfy for all $x\in\R^{d+j}$ that
\begin{equation}\llabel{eq:oracle:secant-auxiliary}
 \Psi_j\hsparen{x}=\E\hsbrackets{f_j\hsparen{x+\delta_j\xi_j+\delta_jW_j}},
\end{equation}
for every $i\in\N\cap\hsbrackets{1,d+j}$ let
$e_{j,i}=\hsparen{\mathbf1_{\hsset{i}}\hsparen{1},\ldots,\mathbf1_{\hsset{i}}\hsparen{d+j}}\in\R^{d+j}$,
and let $U_j\colon\R^{d+j}\times\Omega\to\R$ and
$V_j=\hsparen{V_{j,1},\ldots,V_{j,d+j}}\colon\R^{d+j}\times\Omega\to\R^{d+j}$ satisfy for all
$i\in\N\cap\hsbrackets{1,d+j}$, $x\in\R^{d+j}$ that
\begin{equation}\llabel{secants}
 \begin{gathered}
 V_{j,i}\hsparen{x}
 =\frac{f_j\hsparen{x+\delta_j\xi_j+\delta_jW_j+\delta_j\hsparen{1-W_{j,i}}e_{j,i}}
        -f_j\hsparen{x+\delta_j\xi_j+\delta_jW_j-\delta_j\hsparen{1+W_{j,i}}e_{j,i}}}{2\delta_j}\\
 \text{and}\qquad
 U_j\hsparen{x}=\frac{f_j\hsparen{x+\delta_jW_j+\delta_j\xi_j}
                         +f_j\hsparen{x+\delta_jW_j-\delta_j\xi_j}}{2},
 \end{gathered}
\end{equation}
let $\varphi\colon\R^d\times\R\times\R^{d+1}\to\R^d\times\R^{d+1}$ satisfy for all $p,v\in\R^d$, $b,c\in\R$ that
\begin{equation}\llabel{assembly}
 \varphi\hsparen{p,b,\hsparen{c,v}}=\hsparen{v,\hsparen{b-\hsparen{1-\iota}\hsinner{v,p},cp}},
\end{equation}
let $k\colon\R^d\to\R^{d+1}$, $a\colon\R^d\times\Omega\to\R^{d+1}$, and $\mathbf H\colon\R^{d+1}\times\Omega\to\R^d\times\R^{d+1}$
satisfy for all $x\in\R^d$, $z\in\R^{d+1}$, $w=\hsparen{w_1,w_2}\in\R\times\R^d$ with $w=\mathbf C\hsparen{z}$ that
$k\hsparen{x}=\hsparen{\Psi_0\hsparen{x},\hsparen{\grad{\Psi_0}}\hsparen{x}}$, $a\hsparen{x}=\hsparen{U_0\hsparen{x},V_0\hsparen{x}}$, and
\begin{equation}\llabel{observers}
 \mathbf H\hsparen{z}=\varphi\hsparen{w_2,U_1\hsparen{w},V_1\hsparen{w}},
\end{equation}
let $\mathcal A=\hsparen{\mathcal A_s}_{s\in\hsclosedopen{0,\infty}}\colon\hsclosedopen{0,\infty}\times\R^d\times\Omega\to\R^{d+1}$ and
$\mathcal E=\hsparen{\mathcal E_s}_{s\in\hsclosedopen{0,\infty}}\colon\hsclosedopen{0,\infty}\times\R^d\times\R^d\times\Omega\to\R^{d+1}$ satisfy for all
$s\in\hsclosedopen{0,\infty}$, $x,y\in\R^d$ that
\begin{equation}\llabel{heat-pair}
 \mathcal A_s\hsparen{x}=\frac{a\hsparen{x+s\eta}+a\hsparen{x-s\eta}}{2}
 \qquad\text{and}\qquad
 \mathcal E_s\hsparen{x,y}=\frac{\hsinner{y,\eta}}{2\sqrt2}\hsbrackets{a\hsparen{x+s\eta}-a\hsparen{x-s\eta}},
\end{equation}
let $I=\hsset{1,2,3,4}$, $\kappa_0,\kappa_1,\kappa_2\in\hsclosedopen{0,\infty}$,
$\alpha=\hsparen{0,d,d+1,d+1}$, $\beta=\hsparen{5d+2,1,1,d+1}$, $\gamma=\hsparen{5d+2,\kappa_0,\kappa_1,\kappa_2}$,
$\mathcal U=\hsparen{\hsset{\varnothing},\R^d,\R^{d+1},\R^{d+1}}$,
for every $j\in I$ let $\mathsf F_j\colon\Omega\times\mathcal U_j\to\R^{\beta_j}$ be a function
and let $\mathsf u_j\colon\Omega\times\mathcal U_j\to\hsclosedopen{0,\infty}$ satisfy for all $v\in\mathcal U_j$, $\omega\in\Omega$ that
$\mathsf u_j\hsparen{\omega,v}=\gamma_j$,
assume for all $x\in\R^d$, $z\in\R^{d+1}$, $\omega\in\Omega$ that
$\mathsf F_2\hsparen{\omega,x}=\hsparen{f_0\hsparen{x}}$, $\mathsf F_3\hsparen{\omega,z}=\hsparen{f_1\hsparen{z}}$, $\mathsf F_4\hsparen{\omega,z}=\mathbf C\hsparen{z}$, and
\begin{equation}\llabel{oracles}
 \mathsf F_1\hsparen{\omega,\varnothing}
 =\xi_0\hsparen{\omega}\mathbin{\tupleconcat}W_0\hsparen{\omega}\mathbin{\tupleconcat}
 \xi_1\hsparen{\omega}\mathbin{\tupleconcat}W_1\hsparen{\omega}\mathbin{\tupleconcat}\eta\hsparen{\omega},
\end{equation}
let $\mathcal D=\hsparen{\alpha_j,\beta_j,\mathcal U_j,\mathsf F_j,\mathsf u_j}_{j\in I}$,
$\ell=\hsparen{d,d+1,2d+1,d+1}$, $\mathfrak l=\hsparen{d+1,d+1,d+1,2d+1}$,
and let $N\in\hsparen{\N_0}^{4\times4}$ satisfy
\begin{equation}\llabel{query-counts}
 N=\begin{pmatrix}1&2d+2&0&0\\1&4d+4&0&0\\1&4d+4&0&0\\1&0&2d+4&1\end{pmatrix}\ifnocf.
\end{equation}
\cfadd{lem:oracle:box-secants}
\cfload[.]
Then
\begin{enumerate}[label=(\roman*)]
\item\llabel{measurability} it holds that $a$, $\mathbf H$, $\mathcal A$, and $\mathcal E$ are measurable,
\item\llabel{interfaces} it holds for all $x\in\R^d$, $z\in\R^{d+1}$,
$w=\hsparen{w_1,w_2}\in\R\times\R^d$ with $w=\mathbf C\hsparen{z}$ that
$\E\hsbrackets{a\hsparen{x}}=k\hsparen{x}$,
$\LpNorm{a\hsparen{x}}_{L^2\hsparen{\Prob;\R^{d+1}}}\le1+L_3+L_4$,
$\E\hsbrackets{\mathbf H\hsparen{z}}=\varphi\hsparen{w_2,\Psi_1\hsparen{w},\hsparen{\grad{\Psi_1}}\hsparen{w}}$,
and $\LpNorm{\mathbf H\hsparen{z}}_{L^2\hsparen{\Prob;\R^d\times\R^{d+1}}}\le1+L_0+\hsparen{1+2R}L_1$,
\item\llabel{heat-linearity} it holds for all $s\in\hsclosedopen{0,\infty}$, $x\in\R^d$, $\omega\in\Omega$ that
$\mathcal E_s\hsparen{x,\cdot,\omega}$ is linear,
\item\llabel{heat-zero} it holds for all $x,y\in\R^d$ that $\mathcal A_0\hsparen{x}=a\hsparen{x}$ and $\mathcal E_0\hsparen{x,y}=0$,
\item\llabel{heat-positive} it holds for all $t\in\hsparen{0,\infty}$, $x,y\in\R^d$ that
$\E\hsbrackets{\mathcal A_{\sqrt{2t}}\hsparen{x}}=\hsparen{\heatP_t k}\hsparen{x}$,
$\LpNorm{\mathcal A_{\sqrt{2t}}\hsparen{x}}_{L^2\hsparen{\Prob;\R^{d+1}}}\le1+L_3+L_4$,
$\E\hsbrackets{\mathcal E_{\sqrt{2t}}\hsparen{x,y}}=\sqrt t\,\hsparen{\mathbb{D}_y\heatP_t k}\hsparen{x}$,
and $\LpNorm{\mathcal E_{\sqrt{2t}}\hsparen{x,y}}_{L^2\hsparen{\Prob;\R^{d+1}}}\le2^{-1/2}\hsparen{1+L_3+L_4}\hsabs{y}$,
\item\llabel{modulus} it holds for all $x,y\in\R^{d+1}$ that
$\LpNorm{\mathbf H\hsparen{x}-\mathbf H\hsparen{y}}_{L^2\hsparen{\Prob;\R^d\times\R^{d+1}}}
\le\hsbrackets{\hsparen{1+2R}L_2+2L_1}\hsabs{x-y}$,
and
\item\llabel{work} for all $i\in I$ there exists $\mathcal T_i\in\programspace\hsparen{\Omega,\mathcal D,\mathfrak l_i}$
with $\coord{\mathcal T_i}{3}\ge\ell_i$ such that for all $s\in\hsclosedopen{0,\infty}$, $x,y,p\in\R^d$, $z,v\in\R^{d+1}$,
$\omega\in\Omega$, $u\in\R^{\ell_i}$ with $\hsparen{p,v}=\mathbf H\hsparen{z,\omega}$ and
$u=\coord{\hsparen{x,\hsparen{s}\mathbin{\tupleconcat}x,\hsparen{s}\mathbin{\tupleconcat}x\mathbin{\tupleconcat}y,z}}{i}$
there exists $\hsparen{n,\nu,V,\lambda,\tau}\in
\registerrun\hsparen{\mathcal T_i,u\mathbin{\tupleconcat}\mathop{\tupleconcat}\nolimits_{r=1}^{\coord{\mathcal T_i}{3}-\ell_i}\hsparen{0},\omega}$ such that for all $j\in I$ it holds that
$\operatorname{sel}_{\coord{\mathcal T_i}{3},\mathfrak l_i}\hsparen{V\hsparen{n},\coord{\mathcal T_i}{6}}
=\coord{\hsparen{a\hsparen{x,\omega},\mathcal A_s\hsparen{x,\omega},\mathcal E_s\hsparen{x,y,\omega},p\mathbin{\tupleconcat}v}}{i}$,
$\sum_{r=0}^{n-1}\mathbf1_{\hsset{\hsparen{1,j}}}\hsparen{\tau\hsparen{r}}=N_{i,j}$, and
$\work\hsparen{\hsparen{\lambda\hsparen{0},\lambda\hsparen{1},\ldots,\lambda\hsparen{n-1}}}
\le32\hsparen{d+1}+N_{i,2}\kappa_0+N_{i,3}\kappa_1+N_{i,4}\kappa_2$.
\end{enumerate}
\cfadd{def:rec:directional}
\cfout
\end{athm}
\begin{aproof}
Throughout this proof let $\mathcal X=\sigma\hsparen{\xi_0,W_0}$ and let
$\mathbf X\colon\hsparen{\Omega,\mathcal S}\to\hsparen{\Omega,\mathcal X}$ satisfy for all $\omega\in\Omega$ that
$\mathbf X\hsparen{\omega}=\omega$ \cfload.
\startnewargseq
\argument{
 \lref{secants}; \lref{assembly}; \lref{observers}; \lref{heat-pair};
 the assumption that $f_0$ and $f_1$ are continuous;
 the assumption that $\lipconstant\hsparen{\mathbf C}\le1$;
 the fact that $\xi_0$, $W_0$, $\xi_1$, $W_1$, and $\eta$ are measurable;
}{\cref{prop:oracle:secant-modules.measurability}\dott}

\startnewargseq
\argument{
 \lref{eq:oracle:secant-auxiliary}; \lref{secants};
 the assumption that $\delta_0,\delta_1\in\hsopenclosed{0,1}$;
 the assumption that $f_0$ and $f_1$ are continuous;
 the assumption that $\lipconstant\hsparen{f_0}\le L_4$; the assumption that $\lipconstant\hsparen{f_1}\le L_1$;
 the assumption that for all $j\in\hsset{0,1}$ it holds that $\xi_j$ is standard normal, that $W_j$ is uniformly distributed, and that $\xi_j$ and $W_j$ are independent;
 \cref{lem:oracle:box-secants.smoothness,lem:oracle:box-secants.means,lem:oracle:box-secants.moments,lem:oracle:box-secants.boundedness}
 in \cref{lem:oracle:box-secants} (applied for every $j\in\hsset{0,1}$ with
 $d\curvearrowleft d+j$, $a\curvearrowleft\delta_j$, $b\curvearrowleft\delta_j$,
 $L\curvearrowleft\lipconstant\hsparen{f_j}$, $f\curvearrowleft f_j$,
 $\hsparen{\Omega,\mathcal A,\Prob}\curvearrowleft\hsparen{\Omega,\mathcal S,\Prob}$, $G\curvearrowleft\xi_j$, $W\curvearrowleft W_j$,
 $\hsparen{e_1,\ldots,e_d}\curvearrowleft\hsparen{e_{j,1},\ldots,e_{j,d+j}}$, $\Psi\curvearrowleft\Psi_j$, $U\curvearrowleft U_j$, $V\curvearrowleft V_j$
 in the notation of \cref{lem:oracle:box-secants});
}{that for all $j\in\hsset{0,1}$, $x\in\R^{d+j}$ it holds that $\Psi_j\in C^\infty\hsparen{\R^{d+j},\R}$,
$\E\hsbrackets{U_j\hsparen{x}}=\Psi_j\hsparen{x}$,
$\E\hsbrackets{V_j\hsparen{x}}=\hsparen{\grad{\Psi_j}}\hsparen{x}$,
$\hsabs{U_j\hsparen{x}}\le\supnorm{f_j}_\infty$, and
\begin{equation}\llabel{secant-moments}
 \LpNorm{V_j\hsparen{x}}_{L^2\hsparen{\Prob;\R^{d+j}}}\le\lipconstant\hsparen{f_j}\dott
\end{equation}}
\argument{
 \lref{assembly}; the assumption that $\iota\in\hsset{0,1}$;
 the Cauchy--Schwarz inequality; the triangle inequality;
}{that for all $p,q\in\R^d$, $b,c\in\R$, $u,v\in\R^{d+1}$ it holds that
$\hsabs{\varphi\hsparen{p,b,u}}\le\hsabs{b}+\hsparen{1+\hsabs{p}}\hsabs{u}$ and
\begin{equation}\llabel{assembly-bounds}
 \hsabs{\varphi\hsparen{p,b,u}-\varphi\hsparen{q,c,v}}
 \le\hsabs{b-c}+\hsparen{1+\hsabs{p}}\hsabs{u-v}+\hsabs{v}\hsabs{p-q}\dott
\end{equation}}
\argument{
 \lref{assembly}; \lref{observers}; \lref{secant-moments}; \lref{assembly-bounds};
 the fact that for all $p\in\R^d$ it holds that
 $\R\times\R^{d+1}\ni\hsparen{b,v}\mapsto\varphi\hsparen{p,b,v}\in\R^d\times\R^{d+1}$ is linear;
 the assumption that $\supnorm{f_0}_\infty\le L_3$; the assumption that $\lipconstant\hsparen{f_0}\le L_4$;
 the assumption that $\supnorm{f_1}_\infty\le L_0$; the assumption that $\lipconstant\hsparen{f_1}\le L_1$;
 the assumption that $\supnorm{\mathbf C}_\infty\le2R$; Minkowski's inequality;
}{\cref{prop:oracle:secant-modules.interfaces}\dott}
\startnewargseq
\argument{\lref{heat-pair};}{\cref{prop:oracle:secant-modules.heat-linearity,prop:oracle:secant-modules.heat-zero}\dott}

\startnewargseq
\argument{
 \lref{secants}; \lref{observers};
 the assumption that $f_0$ is continuous;
 the fact that $\mathcal X=\sigma\hsparen{\xi_0,W_0}$;
 the fact that for all $\omega\in\Omega$ it holds that $\mathbf X\hsparen{\omega}=\omega$;
 the fact that $\xi_0$ and $W_0$ are measurable;
 the assumption that $\eta$ and $\hsparen{\xi_0,W_0}$ are independent;
}{that for all $D\in\mathcal X$ it holds that $\mathbf X^{-1}\hsparen{D}=D\in\mathcal S$,
that $\mathbf X$ and $\eta$ are independent, and that for all $B\in\mathcal B\hsparen{\R^{d+1}}$ it holds that
\begin{equation}\llabel{seed-measurability}
 a^{-1}\hsparen{B}\in\mathcal B\hsparen{\R^d}\otimes\mathcal X\dott
\end{equation}}
\argument{
 \lref{heat-pair}; \lref{seed-measurability}; \cref{prop:oracle:secant-modules.interfaces};
 the fact that $\mathbf X$ is measurable; the fact that $\mathbf X$ and $\eta$ are independent;
 the assumption that $\eta$ is standard normal;
 \cref{lem:oracle:paired-heat.state,lem:oracle:paired-heat.mark} in \cref{lem:oracle:paired-heat}
 (applied with $d\curvearrowleft d$, $q\curvearrowleft d+1$, $A\curvearrowleft1+L_3+L_4$,
 $\hsparen{\Omega,\mathcal F,\Prob}\curvearrowleft\hsparen{\Omega,\mathcal S,\Prob}$,
 $\hsparen{X,\mathcal X}\curvearrowleft\hsparen{\Omega,\mathcal X}$, $\xi\curvearrowleft\mathbf X$, $\eta\curvearrowleft\eta$, $a\curvearrowleft a$, $k\curvearrowleft k$,
 $f\curvearrowleft\hsparen{\hsclosedopen{0,\infty}\times\R^d\times\Omega\ni\hsparen{t,x,\omega}\mapsto\mathcal A_{\sqrt{2t}}\hsparen{x,\omega}\in\R^{d+1}}$,
 $g\curvearrowleft\hsparen{\hsclosedopen{0,\infty}\times\R^d\times\R^d\times\Omega\ni\hsparen{t,x,y,\omega}\mapsto\mathcal E_{\sqrt{2t}}\hsparen{x,y,\omega}\in\R^{d+1}}$
 in the notation of \cref{lem:oracle:paired-heat});
}{\cref{prop:oracle:secant-modules.heat-positive}\dott}

\startnewargseq
\argument{
 \lref{eq:oracle:secant-auxiliary}; \lref{secants};
 the assumption that $\delta_1\in\hsopenclosed{0,1}$;
 the assumption that $f_1\in C^1\hsparen{\R^{d+1},\R}$;
 the assumption that $\lipconstant\hsparen{f_1}\le L_1$;
 the assumption that $\lipconstant\hsparen{\grad{f_1}}\le L_2$;
 the assumption that $\xi_1$ is standard normal; the assumption that $W_1$ is uniformly distributed;
 the assumption that $\xi_1$ and $W_1$ are independent;
 \cref{lem:oracle:box-secants.modulus} in \cref{lem:oracle:box-secants} (applied with
 $d\curvearrowleft d+1$, $a\curvearrowleft\delta_1$, $b\curvearrowleft\delta_1$, $L\curvearrowleft L_1$, $f\curvearrowleft f_1$,
 $\hsparen{\Omega,\mathcal A,\Prob}\curvearrowleft\hsparen{\Omega,\mathcal S,\Prob}$, $G\curvearrowleft\xi_1$, $W\curvearrowleft W_1$,
 $\hsparen{e_1,\ldots,e_d}\curvearrowleft\hsparen{e_{1,1},\ldots,e_{1,d+1}}$, $\Psi\curvearrowleft\Psi_1$, $U\curvearrowleft U_1$, $V\curvearrowleft V_1$,
 $K\curvearrowleft L_2$, $\varrho\curvearrowleft\hsparen{\hsclosedopen{0,\infty}\ni r\mapsto r\in\hsclosedopen{0,\infty}}$
 in the notation of \cref{lem:oracle:box-secants});
}{that for all $x,y\in\R^{d+1}$ it holds that
$\hsabs{U_1\hsparen{x}-U_1\hsparen{y}}\le L_1\hsabs{x-y}$ and
\begin{equation}\llabel{shared-increment}
 \LpNorm{V_1\hsparen{x}-V_1\hsparen{y}}_{L^2\hsparen{\Prob;\R^{d+1}}}\le L_2\hsabs{x-y}\dott
\end{equation}}
\argument{
 \lref{observers}; \lref{secant-moments}; \lref{assembly-bounds}; \lref{shared-increment};
 the assumption that $\lipconstant\hsparen{f_1}\le L_1$;
 the assumption that $\lipconstant\hsparen{\mathbf C}\le1$; the assumption that $\supnorm{\mathbf C}_\infty\le2R$;
 Minkowski's inequality;
}{\cref{prop:oracle:secant-modules.modulus}\dott}

\startnewargseq
\argument{
 \cref{def:cost:register.register-replacement}; \lref{secants};
}{that for all $j\in\hsset{0,1}$, $i,r\in\N\cap\hsbrackets{1,d+j}$, $\epsilon\in\hsset{-1,1}$,
$x,b,c,p,q\in\R^{d+j}$, $\omega\in\Omega$
with $b=x+\delta_j W_j\hsparen{\omega}$, $c=\delta_j\xi_j\hsparen{\omega}$, $p=b+c$, and $q=x+c$ it holds that
$U_j\hsparen{x,\omega}=\hsparen{f_j\hsparen{p}+f_j\hsparen{b-c}}/2$,
$\coord{\operatorname{rep}_{d+j,1}\hsparen{p,\hsparen{i},\hsparen{q_i+\epsilon\delta_j}}}{r}
 =p_r\mathbf1_{\N\backslash\hsset{i}}\hsparen{r}
 +\hsparen{q_i+\epsilon\delta_j}\mathbf1_{\hsset{i}}\hsparen{r}$, and
\begin{equation}\llabel{face-inputs}
 V_{j,i}\hsparen{x,\omega}
 =\frac{f_j\hsparen{\operatorname{rep}_{d+j,1}\hsparen{p,\hsparen{i},\hsparen{q_i+\delta_j}}}
       -f_j\hsparen{\operatorname{rep}_{d+j,1}\hsparen{p,\hsparen{i},\hsparen{q_i-\delta_j}}}}{2\delta_j}\dott
\end{equation}}
\argument{
 \cref{def:cost:register.register-selection}; \cref{def:cost:register.register-replacement};
 \cref{def:cost:register.register-arithmetic}; \cref{def:cost:register.register-instructions};
 \cref{def:cost:register.register-transition}; \cref{def:cost:register.register-programs};
 \cref{def:cost:register.register-runs};
 \cref{def:cost:register.register-input-runs}; \cref{set:cost:work.work-trace};
 \lref{oracles}; \lref{face-inputs};
 the fact that for all $P\in\mathfrak P$ with
 $\hsparen{\forall\,\omega\in\Omega\colon\#\operatorname{Run}\hsparen{P,\omega}=1}$ it holds that
 $P\in\programspace\hsparen{\Omega,\mathcal D,\coord{P}{5}}$;
 the assumption that $\delta_0,\delta_1\in\hsopenclosed{0,1}$;
 the assumption that for all $i\in I$, $v\in\mathcal U_i$, $\omega\in\Omega$ it holds that $\mathsf u_i\hsparen{\omega,v}=\gamma_i$;
 the fact that for all $j\in\hsset{0,1}$ it holds that $6\hsparen{d+j}+2\hsparen{d+j}+2\hsparen{d+j}+2=10\hsparen{d+j}+2$;
}{that for all $j\in\hsset{0,1}$ there exists $\mathcal Y\in\programspace\hsparen{\Omega,\mathcal D,d+j+1}$
with $\coord{\mathcal Y}{3}\ge3\hsparen{d+j}$ which satisfies that for all $x\in\R^{d+j}$,
$\omega\in\Omega$, $z\in\R^{\coord{\mathcal Y}{3}}$ with
$\operatorname{sel}_{\coord{\mathcal Y}{3},3\hsparen{d+j}}\hsparen{z,\hsparen{1,2,\ldots,3\hsparen{d+j}}}
=x\mathbin{\tupleconcat}\xi_j\hsparen{\omega}\mathbin{\tupleconcat}W_j\hsparen{\omega}$
there exists $\hsparen{n,\nu,V,\lambda,\tau}\in\registerrun\hsparen{\mathcal Y,z,\omega}$ such that for all $i\in I$ it holds that
$\operatorname{sel}_{\coord{\mathcal Y}{3},d+j+1}\hsparen{V\hsparen{n},\coord{\mathcal Y}{6}}
=\hsparen{U_j\hsparen{x,\omega}}\mathbin{\tupleconcat}V_j\hsparen{x,\omega}$,
$\sum_{r=0}^{n-1}\mathbf1_{\hsset{\hsparen{1,i}}}\hsparen{\tau\hsparen{r}}
=\hsparen{2\hsparen{d+j}+2}\mathbf1_{\hsset{j+2}}\hsparen{i}$, and
\begin{equation}\llabel{secant-work}
 \work\hsparen{\hsparen{\lambda\hsparen{0},\lambda\hsparen{1},\ldots,\lambda\hsparen{n-1}}}
 \le10\hsparen{d+j}+2+\hsparen{2\hsparen{d+j}+2}\kappa_j\dott
\end{equation}}
\argument{
 \lref{heat-pair};
}{that for all $s\in\hsclosedopen{0,\infty}$, $x,y,h\in\R^d$, $u,v\in\R^{d+1}$, $\omega\in\Omega$
with $h=s\eta\hsparen{\omega}$, $u=a\hsparen{x+h,\omega}$, and $v=a\hsparen{x-h,\omega}$ it holds that
\begin{equation}\llabel{heat-register-outputs}
 \mathcal A_s\hsparen{x,\omega}=\frac{u+v}{2}
 \qquad\text{and}\qquad
 \mathcal E_s\hsparen{x,y,\omega}
 =\frac{\hsinner{y,\eta\hsparen{\omega}}}{2\sqrt2}\hsparen{u-v}\dott
\end{equation}}
\argument{
 \lref{assembly}; \lref{observers}; \lref{oracles};
}{that for all $x,q\in\R^{d+1}$, $y=\hsparen{y_1,y_2}\in\R\times\R^d$, $p,v\in\R^d$, $b,c\in\R$, $\omega\in\Omega$
with $y=\mathsf F_4\hsparen{\omega,x}$, $b=U_1\hsparen{y,\omega}$, $\hsparen{c,v}=V_1\hsparen{y,\omega}$,
and $\hsparen{p,q}=\mathbf H\hsparen{x,\omega}$ it holds that
\begin{equation}\llabel{coefficient-register-output}
 p\mathbin{\tupleconcat}q
 =v\mathbin{\tupleconcat}\hsparen{b-\hsparen{1-\iota}\hsinner{v,y_2}}\mathbin{\tupleconcat}\hsparen{cy_2}\dott
\end{equation}}
\argument{
 \cref{def:cost:register.register-selection}; \cref{def:cost:register.register-arithmetic};
 \cref{def:cost:register.register-instructions}; \cref{def:cost:register.register-transition};
 \cref{def:cost:register.register-programs}; \cref{def:cost:register.register-runs};
 \cref{def:cost:register.register-input-runs};
 \cref{set:cost:work.trace-concatenation}; \cref{set:cost:work.work-trace}; \cref{set:cost:work.work-sequence};
 \lref{observers}; \lref{oracles}; \lref{query-counts}; \lref{secant-work};
 \lref{heat-register-outputs}; \lref{coefficient-register-output};
 the fact that for all $P\in\mathfrak P$ with
 $\hsparen{\forall\,\omega\in\Omega\colon\#\operatorname{Run}\hsparen{P,\omega}=1}$ it holds that
 $P\in\programspace\hsparen{\Omega,\mathcal D,\coord{P}{5}}$;
 the assumption that for all $i\in I$, $v\in\mathcal U_i$, $\omega\in\Omega$ it holds that $\mathsf u_i\hsparen{\omega,v}=\gamma_i$;
}{\cref{prop:oracle:secant-modules.work}\dott}
\end{aproof}

\begin{athm}{lemma}{rem:oracle:shared-score-modulus}
Let $d,J\in\N$, $s\in\hsparen{0,\infty}$, $K,L\in\hsclosedopen{0,\infty}$,
$f\in C^1\hsparen{\R^d,\R}$ satisfy $\lipconstant\hsparen{f}\le L$ and $\lipconstant\hsparen{\grad{f}}\le K$,
let $\hsparen{\Omega,\mathcal A,\Prob}$ be a probability space,
let $\xi_i\colon\Omega\to\R^d$, $i\in\hsset{1,2,\ldots,J}$, be \iid\ standard normal \RVs,
and let $V_i\colon\R^d\times\Omega\to\R^d$, $i\in\hsset{1,2,\ldots,J}$, and
$W\colon\R^d\times\Omega\to\R^d$ satisfy for all $x\in\R^d$, $i\in\hsset{1,2,\ldots,J}$ that
\begin{equation}\llabel{observations}
 V_i\hsparen{x}=\frac{\xi_i\hsbrackets{f\hsparen{x+s\xi_i}-f\hsparen{x-s\xi_i}}}{2s}
 \qquad\text{and}\qquad
 W\hsparen{x}=\frac{1}{J}\sum_{k=1}^J V_k\hsparen{x}\ifnocf.
\end{equation}
\cfload[.]
Then it holds for all $x,y\in\R^d$ that
\begin{enumerate}[label=(\roman*)]
\item\llabel{single-observation} it holds that
$\E\hsbrackets{\hsabs{V_1\hsparen{x}-V_1\hsparen{y}}^2}\le2\hsparen{d+2}K^2\hsabs{x-y}^2$ and
\item\llabel{averaged-observation} it holds that
$\LpNorm{W\hsparen{x}-W\hsparen{y}}_{L^2\hsparen{\Prob;\R^d}}
\le K\hsbrackets{1+2\hsparen{d+2}/J}^{1/2}\hsabs{x-y}$.
\end{enumerate}
\cfout
\end{athm}
\begin{aproof}
Throughout this proof for every $x,y\in\R^d$ let $\mathbf h_{x,y}\colon\R^d\to\R$ and
$\boldsymbol\Phi_{x,y}\colon\R^d\to\R$ satisfy for all $z\in\R^d$ that
\begin{equation}\llabel{translated-functions}
 \mathbf h_{x,y}\hsparen{z}=f\hsparen{x+z}-f\hsparen{y+z}
 \qquad\text{and}\qquad
 \boldsymbol\Phi_{x,y}\hsparen{z}=\E\hsbrackets{\mathbf h_{x,y}\hsparen{z+s\xi_1}}\ifnocf.
\end{equation}
\cfload[.]
\startnewargseq
\argument{
 \lref{translated-functions};
 the assumption that $f\in C^1\hsparen{\R^d,\R}$;
 the assumption that $\lipconstant\hsparen{f}\le L$;
 the assumption that $\lipconstant\hsparen{\grad{f}}\le K$;
 the mean value theorem; the triangle inequality;
}{that for all $x,y\in\R^d$ it holds that $\supnorm{\mathbf h_{x,y}}_\infty\le L\hsabs{x-y}$ and
\begin{equation}\llabel{translated-lipschitz}
 \lipconstant\hsparen{\boldsymbol\Phi_{x,y}}\le\lipconstant\hsparen{\mathbf h_{x,y}}
 \le\supnorm{\grad{\mathbf h_{x,y}}}_\infty\le K\hsabs{x-y}\dott
\end{equation}}
\argument{
 \lref{observations};
 \lref{translated-functions};
 \lref{translated-lipschitz};
 the assumption that $\xi_1$ is a standard normal \RV;
 \cref{lem:oracle:symmetric.smoothness,lem:oracle:symmetric.means,lem:oracle:symmetric.moment} in
 \cref{lem:oracle:symmetric} (applied for every $x,y\in\R^d$ with
 $d\curvearrowleft d$, $L\curvearrowleft K\hsabs{x-y}$, $s\curvearrowleft s$, $w\curvearrowleft0$,
 $f\curvearrowleft\mathbf h_{x,y}$, $\hsparen{\Omega,\mathcal A,\Prob}\curvearrowleft\hsparen{\Omega,\mathcal A,\Prob}$,
 $G\curvearrowleft \xi_1$, $\Phi\curvearrowleft\boldsymbol\Phi_{x,y}$,
 $U\curvearrowleft\hsparen{\mathbf h_{x,y}\hsparen{s\xi_1}+\mathbf h_{x,y}\hsparen{-s\xi_1}}/2$,
 $V\curvearrowleft V_1\hsparen{x}-V_1\hsparen{y}$ in the notation of \cref{lem:oracle:symmetric});
}{that for all $x,y\in\R^d$ it holds that
$\E\hsbrackets{\hsabs{V_1\hsparen{x}-V_1\hsparen{y}}^2}\le2\hsparen{d+2}K^2\hsabs{x-y}^2$ and
\begin{equation}\llabel{single-moments}
 \hsabs{\E\hsbrackets{V_1\hsparen{x}-V_1\hsparen{y}}}
 =\hsabs{\hsparen{\grad{\boldsymbol\Phi_{x,y}}}\hsparen{0}}\le K\hsabs{x-y}\dott
\end{equation}}
\argument{
 \lref{observations};
 \lref{single-moments};
 the assumption that $\xi_1,\ldots,\xi_J$ are \iid;
}{that for all $x,y\in\R^d$ it holds that
\begin{equation}\llabel{batch-moment}
 \begin{aligned}
 \E\hsbrackets{\hsabs{W\hsparen{x}-W\hsparen{y}}^2}
 &=\frac{1}{J}\E\hsbrackets{\hsabs{V_1\hsparen{x}-V_1\hsparen{y}}^2}
 +\frac{J-1}{J}\hsabs{\E\hsbrackets{V_1\hsparen{x}-V_1\hsparen{y}}}^2\\
 &\le\hsparen[\bigg]{1+\frac{2\hsparen{d+2}}{J}}K^2\hsabs{x-y}^2\dott
 \end{aligned}
\end{equation}}
\argument{\lref{single-moments}; \lref{batch-moment};}{
 \cref{rem:oracle:shared-score-modulus.single-observation,rem:oracle:shared-score-modulus.averaged-observation}\dott}
\end{aproof}

\subsection{Value observations with time and spatial parameters}

\begin{athm}{setting}{set:oracle:spacetime}
Assume \cref{set:cost:work}, let $T\in\hsparen{0,\infty}$, $L_0,L_1,L_2,G_0,G_1\in\R$,
for every $R\in\R$ let $K_R\in\R$,
for every $d\in\N$ let $g_d\in C\hsparen{\R^d,\R}$,
$F_d=\hsparen{F_d\hsparen{t,x,z}}_{\hsparen{t,x,z}\in\hsbrackets{0,T}\times\R^d\times\R^{d+1}}
\in C\hsparen{\hsbrackets{0,T}\times\R^d\times\R^{d+1},\R}$
satisfy for all $t\in\hsbrackets{0,T}$, $x,y\in\R^d$, $z\in\R^{d+1}$ that
$F_d\hsparen{t,\cdot,\cdot}\in C^1\hsparen{\R^{2d+1},\R}$,
$\grad[\hsparen{x,z}]{F_d}\in C\hsparen{\hsbrackets{0,T}\times\R^d\times\R^{d+1},\R^{2d+1}}$,
$\hsabs{g_d\hsparen{x}}\le G_0$, $\hsabs{g_d\hsparen{x}-g_d\hsparen{y}}\le G_1\hsabs{x-y}$,
$\hsabs{F_d\hsparen{t,x,0}}\le L_0$, $\lipconstant\hsparen{F_d\hsparen{t,x,\cdot}}\le L_1$, and
\begin{equation}\llabel{eq:spacetime:bounds}
 \hsabs{\hsparen{\grad[x]{F_d}}\hsparen{t,x,z}}\le L_2,
\end{equation}
and assume for all $d\in\N$, $R\in\hsclosedopen{1,\infty}$, $t\in\hsbrackets{0,T}$, $x\in\R^d$,
$z,v\in\R^{d+1}$ with $\max\hsset{\hsabs{z},\hsabs{v}}\le R$ that
\begin{equation}\llabel{state-modulus}
 \hsabs{\hsparen{\grad[\hsparen{x,z}]{F_d}}\hsparen{t,x,z}-\hsparen{\grad[\hsparen{x,z}]{F_d}}\hsparen{t,x,v}}
 \le K_R\hsabs{z-v}\ifnocf.
\end{equation}
\cfload[.]
\end{athm}

\begin{athm}{proposition}{prop:oracle:spacetime}
Assume \cref{set:oracle:spacetime}, let $\hsparen{\Omega,\mathcal A,\Prob}$ be a probability space,
let $d\in\N$, $\delta_1,\delta_2\in\hsopenclosed{0,1}$,
let $u=\hsparen{u\hsparen{t,x}}_{\hsparen{t,x}\in\hsbrackets{0,T}\times\R^d}
\colon\hsbrackets{0,T}\times\R^d\to\R$ be a \mildsolution\ solution of $\hsparen{F_d,g_d}$,
let $\lambda_1,\lambda_2,\lambda_3,\lambda_4\in\R$ satisfy
$\lambda_1=1+e^{L_1T}\hsparen{G_0+TL_0+G_1+TL_2}$, $\lambda_2=L_0+2\lambda_1L_1$, and
\begin{equation}\llabel{radii}
 \lambda_3=L_1+\frac{5\lambda_2}{2\lambda_1}
 \qquad\text{and}\qquad
 \lambda_4=\lambda_3+L_2,
\end{equation}
let $a\colon\R\to\R$ and $\chi\colon\R\to\R$ satisfy for all $q\in\R$ that
\begin{equation}\llabel{cutoff}
 \textstyle a\hsparen{q}=\clip_{0,1}\hsparen[\big]{\frac{q-\hsparen{\lambda_1}^2}{3\hsparen{\lambda_1}^2}}
 \qquad\text{and}\qquad
 \chi\hsparen{q}=1-10\hsparen{a\hsparen{q}}^3+15\hsparen{a\hsparen{q}}^4-6\hsparen{a\hsparen{q}}^5,
\end{equation}
let $f=\hsparen{f\hsparen{t,x,z}}_{\hsparen{t,x,z}\in\hsbrackets{0,T}\times\R^d\times\R^{d+1}}
\colon\hsbrackets{0,T}\times\R^d\times\R^{d+1}\to\R$ satisfy for all
$t\in\hsbrackets{0,T}$, $x\in\R^d$, $z\in\R^{d+1}$ that
$f\hsparen{t,x,z}=\chi\hsparen{\hsabs{z}^2}F_d\hsparen{t,x,z}$,
let $\xi_1\colon\Omega\to\R^d$, $\xi_2\colon\Omega\to\R^{d+1}$, and $\xi_3\colon\Omega\to\R^d$ be independent standard normal \RVs,
let $\mathcal G_j\colon\Omega\to\R^{2d+1}$, $j\in\N$, be \iid\ standard normal \RVs,
let $\Phi=\hsparen{\Phi\hsparen{t,x,z}}_{t\in\hsbrackets{0,T},\,x\in\R^d,\,z=\hsparen{z_1,z_2}\in\R\times\R^d}
\colon\hsbrackets{0,T}\times\R^d\times\R^{d+1}\to\R$ and $\varphi\colon\R^d\to\R$ satisfy for all
$t\in\hsbrackets{0,T}$, $x\in\R^d$, $z\in\R^{d+1}$ that
\begin{equation}\llabel{eq:spacetime:primitive}
 \Phi\hsparen{t,x,z}=\E\hsbrackets{f\hsparen{t,x+\delta_2\xi_1,z+\delta_2\xi_2}}
 \qquad\text{and}\qquad
 \varphi\hsparen{x}=\E\hsbrackets{g_d\hsparen{x+\delta_1\xi_3}},
\end{equation}
let $\rho,\kappa,c\in\R$ satisfy $\rho=1+G_0+T\lambda_2+G_1+2\lambda_2\hsparen{T/\pi}^{1/2}$,
$\kappa=100\hsparen{1+\lambda_1}^2\hsparen{1+\lambda_2+L_1+L_2+K_{2\lambda_1+1}}$, and
$c=10^6\hsparen{1+T+\lambda_1+\lambda_2+L_1+L_2+G_0+G_1}^4$,
let $\mathfrak C=\hsparen{\mathfrak C_1,\mathfrak C_2}\colon\R^{d+1}\to\R\times\R^d$
satisfy for all $z\in\R^{d+1}$ that
\begin{equation}\llabel{arithmetic-clamp}
 \mathfrak C\hsparen{z}=z\min\hsset[\bigg]{1,\frac{2\rho^2}{\rho^2+\hsinner{z,z}}},
\end{equation}
for every $i\in\R$ let $H_i\colon\hsbrackets{0,T}\times\R^d\times\R^{d+1}\to\R^d\times\R^{d+1}$
satisfy for all $t\in\hsbrackets{0,T}$, $x,y\in\R^d$, $z\in\R^{d+1}$, $w=\hsparen{w_1,w_2}\in\R\times\R^d$
with $w=\mathfrak C\hsparen{z}$ and $y=\hsparen{\grad[z_2]{\Phi}}\hsparen{t,x,w}$ that
\begin{equation}\llabel{coefficient}
 H_i\hsparen{t,x,z}=\hsparen[\Big]{y,\hsparen[\big]{\Phi\hsparen{t,x,w}-\hsparen{1-i}\hsinner{y,w_2},
 \hsparen{\grad[x]{\Phi}}\hsparen{t,x,w}+\hsparen{\partial_{z_1}\Phi}\hsparen{t,x,w}w_2}},
\end{equation}
let $U_1=\N$, let $U_2=\hsset{x=\hsparen{x_1,\ldots,x_{2d+2}}\in\R^{2d+2}\colon x_1\in\hsbrackets{0,T}}$,
let $\mathbf{F}_1\colon\Omega\times U_1\to\R^{2d+1}$ and $\mathbf{F}_2\colon\Omega\times U_2\to\R$ satisfy for all
$\omega\in\Omega$, $j\in\N$, $t\in\hsbrackets{0,T}$, $x\in\R^d$, $z\in\R^{d+1}$ that
\begin{equation}\llabel{supplied-values}
 \mathbf{F}_1\hsparen{\cdot,j}=\mathcal G_j
 \qquad\text{and}\qquad
 \mathbf{F}_2\hsparen{\omega,\hsparen{t}\mathbin{\tupleconcat}x\mathbin{\tupleconcat}z}=F_d\hsparen{t,x,z},
\end{equation}
let $\mathsf u_1\colon\Omega\times U_1\to\hsclosedopen{0,\infty}$ and
$\mathsf u_2\colon\Omega\times U_2\to\hsclosedopen{0,\infty}$ satisfy for all $\omega\in\Omega$, $j\in U_1$, $y\in U_2$ that
\begin{equation}\llabel{supplied-charges}
 \mathsf u_1\hsparen{\omega,j}=2d+1\qquad\text{and}\qquad \mathsf u_2\hsparen{\omega,y}=1,
\end{equation}
and let $\mathcal D=\hsparen{\hsparen{1,2d+1,U_1,\mathbf{F}_1,\mathsf u_1},
\hsparen{2d+2,1,U_2,\mathbf{F}_2,\mathsf u_2}}$ \cfload.
Then there exists $v=\hsparen{v\hsparen{t,x}}_{\hsparen{t,x}\in\hsbrackets{0,T}\times\R^d}
\in C\hsparen{\hsbrackets{0,T}\times\R^d,\R}$ such that
\begin{enumerate}[label=(\roman*)]
\item\llabel{continuity} it holds that $\Phi\in C\hsparen{\hsbrackets{0,T}\times\R^d\times\R^{d+1},\R}$,
\item\llabel{smoothing} it holds for all $t\in\hsbrackets{0,T}$, $\alpha\in\hsparen{\N_0}^{2d+1}$ that
$\Phi\hsparen{t,\cdot,\cdot}\in C^\infty\hsparen{\R^{2d+1},\R}$, $\supnorm{\Phi}_\infty\le\lambda_2$,
$\sup_{x\in\R^d}\lipconstant\hsparen{\Phi\hsparen{t,x,\cdot}}\le\lambda_3$, and
$\sup_{s\in\hsbrackets{0,T},\,y\in\R^d,\,z\in\R^{d+1}}
\hsabs{\hsparen{\partial_{\hsparen{x,z}}^\alpha\Phi}\hsparen{s,y,z}}<\infty$,
\item\llabel{modulus} it holds for all $t\in\hsbrackets{0,T}$, $x\in\R^d$, $z,b\in\R^{d+1}$ that
$\hsabs{\hsparen{\grad[\hsparen{x,z}]{\Phi}}\hsparen{t,x,z}-\hsparen{\grad[\hsparen{x,z}]{\Phi}}\hsparen{t,x,b}}
\le\kappa\hsabs{z-b}$,
\item\llabel{observations} for all $i\in\hsset{0,1}$ there exists a measurable
$\mathcal H\colon\hsbrackets{0,T}\times\R^d\times\R^{d+1}\times\Omega\to\R^d\times\R^{d+1}$ such that
\begin{enumerate}[label=(\alph*)]
\item\llabel{observation-estimates} it holds for all $t\in\hsbrackets{0,T}$, $x\in\R^d$, $z,b\in\R^{d+1}$ that
$\LpNorm{\mathcal H\hsparen{t,x,z}}_{L^2\hsparen{\Prob;\R^d\times\R^{d+1}}}\le c$,
$\E\hsbrackets{\mathcal H\hsparen{t,x,z}}=H_i\hsparen{t,x,z}$, and
$\LpNorm{\mathcal H\hsparen{t,x,z}-\mathcal H\hsparen{t,x,b}}_{L^2\hsparen{\Prob;\R^d\times\R^{d+1}}}
\le c\hsparen{1+\kappa}\hsabs{z-b}$
and
\item\llabel{work} there exists $\mathcal T\in\programspace\hsparen{\Omega,\mathcal D,2d+1}$ with
$\coord{\mathcal T}{3}\ge2d+2$ such that for all $t\in\hsbrackets{0,T}$, $x,p\in\R^d$, $z,q\in\R^{d+1}$,
$\omega\in\Omega$, $r\in\R^{\coord{\mathcal T}{3}}$ with $\hsparen{p,q}=\mathcal H\hsparen{t,x,z,\omega}$ and
$r=\hsparen{t}\mathbin{\tupleconcat}x\mathbin{\tupleconcat}z\mathbin{\tupleconcat}\mathop{\tupleconcat}\nolimits_{j=1}^{\coord{\mathcal T}{3}-2d-2}\hsparen{0}$
there exists $\hsparen{\ell,\nu,V,\mu,\tau}\in\registerrun\hsparen{\mathcal T,r,\omega}$ such that for all $j\in\hsset{1,2}$ it holds that
$\operatorname{sel}_{\coord{\mathcal T}{3},2d+1}\hsparen{V\hsparen{\ell},\coord{\mathcal T}{6}}=p\mathbin{\tupleconcat}q$,
$\sum_{k=0}^{\ell-1}\mathbf1_{\hsset{\hsparen{1,j}}}\hsparen{\tau\hsparen{k}}=j\hsparen{8d+14}$, and
$\work\hsparen{\hsparen{\mu\hsparen{0},\mu\hsparen{1},\ldots,\mu\hsparen{\ell-1}}}\le c\hsparen{d+1}^2$,
\end{enumerate}
\item\llabel{regularized-solution} it holds that $v$ is a \mildsolution\ solution of $\hsparen{\Phi,\varphi}$, and
\item\llabel{bias} it holds that
$\supnorm{u\hsparen{T,\cdot}-v\hsparen{T,\cdot}}_\infty
\le e^{\lambda_3 T}\hsparen{G_1\delta_1\sqrt d+T\lambda_4\delta_2\sqrt{2d+1}}$.
\end{enumerate}
\cfout
\end{athm}
\begin{aproof}
Throughout this proof let $\beta\colon\R^{d+1}\to\R$ satisfy for all $z\in\R^{d+1}$ that
\begin{equation}\llabel{radial-cutoff}
 \beta\hsparen{z}=\chi\hsparen{\hsabs{z}^2}\ifnocf.
\end{equation}
\cfload[.]
\startnewargseq
\argument{
 \cref{set:oracle:spacetime.eq:spacetime:bounds}; \lref{radii}; \lref{cutoff}; \lref{radial-cutoff};
 the fact that for all $q\in\R$ it holds that $\clip_{0,1}\hsparen{q}=\max\hsset{0,\min\hsset{1,q}}$;
 the fact that for all $q\in\hsbrackets{0,1}$ it holds that $30q^2\hsparen{1-q}^2\le15/8$;
 the fact that for all $q\in\hsbrackets{0,1}$ it holds that $\hsabs{60q\hsparen{1-q}\hsparen{1-2q}}\le15$;
 the chain rule;
}{that $\beta\in C^2\hsparen{\R^{d+1},\R}$, that for all $z\in\R^{d+1}$ with $\hsabs{z}\le \lambda_1$ it holds that
$\beta\hsparen{z}=1$, that for all $z\in\R^{d+1}$ with $\hsabs{z}\ge2\lambda_1$ it holds that
$\beta\hsparen{z}=0$ and $\hsparen{\grad{\beta}}\hsparen{z}=0$, and that for all $z\in\R^{d+1}$ it holds that
\begin{equation}\llabel{cutoff-estimates}
 0\le\beta\hsparen{z}\le1,\qquad
 \hsabs{\hsparen{\grad{\beta}}\hsparen{z}}\le\frac{5}{2\lambda_1},
 \qquad\text{and}\qquad
 \operatornorm{\hsparen{\Hess{\beta}}\hsparen{z}}_{\op}\le\frac{30}{\hsparen{\lambda_1}^2}\dott
\end{equation}}
\argument{
 \lref{radial-cutoff};
 the assumption that for all $t\in\hsbrackets{0,T}$, $x\in\R^d$, $z\in\R^{d+1}$ it holds that
 $f\hsparen{t,x,z}=\chi\hsparen{\hsabs{z}^2}F_d\hsparen{t,x,z}$;
}{that for all $t\in\hsbrackets{0,T}$, $x\in\R^d$, $z\in\R^{d+1}$ it holds that
\begin{equation}\llabel{cutoff-product}
 f\hsparen{t,x,z}=\beta\hsparen{z}F_d\hsparen{t,x,z}\dott
\end{equation}}
\argument{
 \cref{set:oracle:spacetime.eq:spacetime:bounds};
 \lref{radii}; \lref{cutoff-estimates}; \lref{cutoff-product};
 the assumption that $F_d\in C\hsparen{\hsbrackets{0,T}\times\R^d\times\R^{d+1},\R}$;
 the assumption that for all $t\in\hsbrackets{0,T}$ it holds that $F_d\hsparen{t,\cdot,\cdot}\in C^1\hsparen{\R^{2d+1},\R}$;
 the fact that $\beta\in C^2\hsparen{\R^{d+1},\R}$;
 the fact that for all $z\in\R^{d+1}$ with $\hsabs{z}\ge2\lambda_1$ it holds that
 $\beta\hsparen{z}=0$ and $\hsparen{\grad{\beta}}\hsparen{z}=0$;
 the product rule; the triangle inequality;
}{that $f\in C\hsparen{\hsbrackets{0,T}\times\R^d\times\R^{d+1},\R}$,
that for all $t\in\hsbrackets{0,T}$ it holds that $f\hsparen{t,\cdot,\cdot}\in C^1\hsparen{\R^{2d+1},\R}$,
that for all $t\in\hsbrackets{0,T}$, $x\in\R^d$, $z\in\R^{d+1}$ with $\hsabs{z}\ge2\lambda_1$ it holds that
$\hsparen{\grad[\hsparen{x,z}]{f}}\hsparen{t,x,z}=0$,
and that for all $t\in\hsbrackets{0,T}$, $x\in\R^d$, $z\in\R^{d+1}$ it holds that
\begin{equation}\llabel{cutoff-bounds}
 \hsabs{f\hsparen{t,x,z}}\le \lambda_2,\qquad
 \hsabs{\hsparen{\grad[z]{f}}\hsparen{t,x,z}}\le\lambda_3,
 \qquad\text{and}\qquad
 \hsabs{\hsparen{\grad[x]{f}}\hsparen{t,x,z}}\le L_2\dott
\end{equation}}
\argument{
 \cref{set:oracle:spacetime.eq:spacetime:bounds};
 \cref{set:oracle:spacetime.state-modulus};
 \lref{radii}; \lref{cutoff-estimates}; \lref{cutoff-product};
 the assumption that for all $t\in\hsbrackets{0,T}$ it holds that $F_d\hsparen{t,\cdot,\cdot}\in C^1\hsparen{\R^{2d+1},\R}$;
 the fact that $\beta\in C^2\hsparen{\R^{d+1},\R}$;
 the fact that $\kappa=100\hsparen{1+\lambda_1}^2\hsparen{1+\lambda_2+L_1+L_2+K_{2\lambda_1+1}}$;
 the product rule; the mean value theorem; the triangle inequality;
}{that for all $t\in\hsbrackets{0,T}$, $x\in\R^d$, $z,b\in\R^{d+1}$
with $\max\hsset{\hsabs{z},\hsabs{b}}\le2\lambda_1$ it holds that
\begin{equation}\llabel{cutoff-local-modulus}
 \begin{aligned}
 &\hsabs{\hsparen{\grad[\hsparen{x,z}]{f}}\hsparen{t,x,z}-\hsparen{\grad[\hsparen{x,z}]{f}}\hsparen{t,x,b}}\\
 &\quad\le\hsparen[\bigg]{K_{2\lambda_1+1}+\frac{5\hsparen{L_1+L_2}}{\lambda_1}+\frac{30\lambda_2}{\hsparen{\lambda_1}^2}}
 \hsabs{z-b}\le\kappa\hsabs{z-b}\dott
 \end{aligned}
\end{equation}}
\argument{
 \lref{cutoff-local-modulus};
 the fact that for all $t\in\hsbrackets{0,T}$, $x\in\R^d$, $z\in\R^{d+1}$ with $\hsabs{z}\ge2\lambda_1$ it holds that
 $\hsparen{\grad[\hsparen{x,z}]{f}}\hsparen{t,x,z}=0$;
 the fact that for all $z,b\in\R^{d+1}$ with $\hsabs{z}\le2\lambda_1\le\hsabs{b}$ there exists
 $s\in\hsbrackets{0,1}$ such that $\hsabs{z+s\hsparen{b-z}}=2\lambda_1$;
}{that for all $t\in\hsbrackets{0,T}$, $x\in\R^d$, $z,b\in\R^{d+1}$ it holds that
\begin{equation}\llabel{cutoff-modulus}
 \hsabs{\hsparen{\grad[\hsparen{x,z}]{f}}\hsparen{t,x,z}-\hsparen{\grad[\hsparen{x,z}]{f}}\hsparen{t,x,b}}
 \le\kappa\hsabs{z-b}\dott
\end{equation}}
\argument{
 \cref{set:oracle:spacetime.eq:spacetime:bounds};
 \lref{radii};
 the assumption that $F_d\in C\hsparen{\hsbrackets{0,T}\times\R^d\times\R^{d+1},\R}$;
 the assumption that for all $t\in\hsbrackets{0,T}$ it holds that $F_d\hsparen{t,\cdot,\cdot}\in C^1\hsparen{\R^{2d+1},\R}$;
 the assumption that $u$ is a \mildsolution\ solution of $\hsparen{F_d,g_d}$;
 the mean value theorem;
 \cref{prop:analytic:solution-h.uniqueness,prop:analytic:solution-h.boundedness,prop:analytic:solution-h.lipschitz}
 in \cref{prop:analytic:solution-h} (applied with $d\curvearrowleft d$, $T\curvearrowleft T$,
 $L_1\curvearrowleft L_0$, $L_2\curvearrowleft L_1$, $L_3\curvearrowleft L_2$,
 $L_4\curvearrowleft G_0$, $L_5\curvearrowleft G_1$, $F\curvearrowleft F_d$, $g\curvearrowleft g_d$
 in the notation of \cref{prop:analytic:solution-h});
}{that for all $t\in\hsbrackets{0,T}$ it holds that
\begin{equation}\llabel{eq:spacetime:attained}
 \supnorm{u\hsparen{t,\cdot}}_\infty\le e^{L_1t}\hsparen{G_0+tL_0}
 \qquad\text{and}\qquad
 \lipconstant\hsparen{u\hsparen{t,\cdot}}\le e^{L_1t}\hsparen{G_1+tL_2}\dott
\end{equation}}
\argument{
 \lref{radii}; \lref{cutoff-product}; \lref{eq:spacetime:attained};
 the assumption that $u$ is a \mildsolution\ solution of $\hsparen{F_d,g_d}$;
 the fact that for all $z\in\R^{d+1}$ with $\hsabs{z}\le\lambda_1$ it holds that $\beta\hsparen{z}=1$;
}{that for all $t\in\hsopenclosed{0,T}$, $x\in\R^d$ it holds that
$\hsabs{\hsparen{u\hsparen{t,x},\hsparen{\grad[x]{u}}\hsparen{t,x}}}\le \lambda_1-1$ and
\begin{equation}\llabel{cutoff-support}
 f\hsparen[\big]{t,x,\hsparen{u\hsparen{t,x},\hsparen{\grad[x]{u}}\hsparen{t,x}}}
 =F_d\hsparen[\big]{t,x,\hsparen{u\hsparen{t,x},\hsparen{\grad[x]{u}}\hsparen{t,x}}}\dott
\end{equation}}
\argument{
 \cref{def:analytic:mild-h.identity}; \lref{cutoff-support};
 the assumption that $u$ is a \mildsolution\ solution of $\hsparen{F_d,g_d}$;
 the fact that $f\in C\hsparen{\hsbrackets{0,T}\times\R^d\times\R^{d+1},\R}$;
}{that $u$ is a \mildsolution\ solution of $\hsparen{f,g_d}$\dott}
\argument{
 \cref{set:oracle:spacetime.eq:spacetime:bounds}; \lref{radii}; \lref{eq:spacetime:primitive}; \lref{cutoff-bounds};
 the fact that for all $t\in\hsbrackets{0,T}$ it holds that $f\hsparen{t,\cdot,\cdot}\in C^1\hsparen{\R^{2d+1},\R}$;
 the dominated convergence theorem; the mean value theorem; the triangle inequality;
}{that $\varphi\in C\hsparen{\R^d,\R}$, that $\supnorm{\varphi}_\infty\le G_0$, that $\lipconstant\hsparen{\varphi}\le G_1$,
and that for all $t\in\hsbrackets{0,T}$, $x\in\R^d$, $z\in\R^{d+1}$ it holds that
$\lipconstant\hsparen{\Phi\hsparen{t,\cdot,z}}\le L_2$ and
\begin{equation}\llabel{smoothed-gradient}
 \hsparen{\grad[\hsparen{x,z}]{\Phi}}\hsparen{t,x,z}
 =\E\hsbrackets[\big]{\hsparen{\grad[\hsparen{x,z}]{f}}\hsparen{t,x+\delta_2\xi_1,z+\delta_2\xi_2}}\dott
\end{equation}}
\argument{
 \lref{eq:spacetime:primitive};
 \lref{cutoff-bounds}; \lref{cutoff-modulus}; \lref{smoothed-gradient};
 the assumption that $\delta_2\in\hsopenclosed{0,1}$;
 the fact that $f\in C\hsparen{\hsbrackets{0,T}\times\R^d\times\R^{d+1},\R}$;
 the fact that for all $\alpha\in\hsparen{\N_0}^{2d+1}$ it holds that
 $\int_{\R^{2d+1}}\hsabs{\partial_b^\alpha e^{-\hsabs{b}^2/2}}\dd b<\infty$;
 Young's convolution inequality; the dominated convergence theorem;
 the mean value theorem; the triangle inequality;
}{\lref{continuity,smoothing,modulus}\dott}

\startnewargseq
\argument{
 \lref{smoothed-gradient};
 \lref{continuity,smoothing};
 the fact that $\varphi\in C\hsparen{\R^d,\R}$;
 the fact that $\supnorm{\varphi}_\infty\le G_0$;
 the fact that $\lipconstant\hsparen{\varphi}\le G_1$;
 \cref{prop:analytic:solution-h.solution} in \cref{prop:analytic:solution-h}
 (applied with $d\curvearrowleft d$, $T\curvearrowleft T$, $L_1\curvearrowleft \lambda_2$,
 $L_2\curvearrowleft\lambda_3$, $L_3\curvearrowleft L_2$, $L_4\curvearrowleft G_0$,
 $L_5\curvearrowleft G_1$, $F\curvearrowleft\Phi$, $g\curvearrowleft\varphi$ in the notation of
 \cref{prop:analytic:solution-h});
}{that there exists $v=\hsparen{v\hsparen{t,x}}_{\hsparen{t,x}\in\hsbrackets{0,T}\times\R^d}
\in C\hsparen{\hsbrackets{0,T}\times\R^d,\R}$ which satisfies that $v$ is a
\mildsolution\ solution of $\hsparen{\Phi,\varphi}$\dott}
\startnewargseq
\argument{
 \cref{set:oracle:spacetime.eq:spacetime:bounds}; \lref{radii}; \lref{eq:spacetime:primitive}; \lref{cutoff-bounds};
 the assumption that $\xi_3$ is a standard normal \RV;
 the fact that for all $t\in\hsbrackets{0,T}$ it holds that $f\hsparen{t,\cdot,\cdot}\in C^1\hsparen{\R^{2d+1},\R}$;
 the mean value theorem; the triangle inequality; the Cauchy--Schwarz inequality;
}{that
\begin{equation}\llabel{smoothing-errors}
 \supnorm{\Phi-f}_\infty\le\lambda_4\delta_2\sqrt{2d+1}
 \qquad\text{and}\qquad
 \supnorm{\varphi-g_d}_\infty\le G_1\delta_1\sqrt d\dott
\end{equation}}
\argument{
 \cref{set:oracle:spacetime.eq:spacetime:bounds}; \lref{cutoff-bounds}; \lref{smoothed-gradient}; \lref{smoothing-errors};
 \lref{continuity,smoothing};
 the fact that $f\in C\hsparen{\hsbrackets{0,T}\times\R^d\times\R^{d+1},\R}$;
 the fact that $\varphi\in C\hsparen{\R^d,\R}$;
 the fact that $\supnorm{\varphi}_\infty\le G_0$;
 the fact that $\lipconstant\hsparen{\varphi}\le G_1$;
 the fact that $u$ is a \mildsolution\ solution of $\hsparen{f,g_d}$;
 the fact that $v$ is a \mildsolution\ solution of $\hsparen{\Phi,\varphi}$;
 the mean value theorem; the triangle inequality;
 \cref{lem:analytic:comparison-h} (applied with $d\curvearrowleft d$, $T\curvearrowleft T$,
 $L_1\curvearrowleft\lambda_3$, $L_2\curvearrowleft L_2$, $L_3\curvearrowleft\max\hsset{G_0,G_1}$,
 $L_4\curvearrowleft G_1\delta_1\sqrt d$, $L_5\curvearrowleft\lambda_4\delta_2\sqrt{2d+1}$,
 $F_1\curvearrowleft f$, $F_2\curvearrowleft\Phi$, $g_1\curvearrowleft g_d$, $g_2\curvearrowleft\varphi$,
 $\hsparen{u_1,u_2}\curvearrowleft\hsparen{u,v}$ in the notation of \cref{lem:analytic:comparison-h});
}{\lref{regularized-solution,bias}\dott}

\startnewargseq
\argument{
 \lref{arithmetic-clamp}; the fact that $\rho>0$;
 the chain rule; the spectral theorem for symmetric matrices;
}{that for all $z,e\in\R^{d+1}$ with $\hsabs{z}>\rho$ it holds that
\begin{equation}\llabel{clamp-differential}
 \hsabs{\mathfrak C'\hsparen{z}e}
 =\frac{2\rho^2}{\rho^2+\hsabs{z}^2}
 \hsabs[\bigg]{e-\frac{2\hsinner{z,e}z}{\rho^2+\hsabs{z}^2}}\le\hsabs{e}\dott
\end{equation}}
\argument{
 \lref{arithmetic-clamp}; \lref{clamp-differential}; the fact that $\rho>0$;
 the fact that for all $r\in\hsclosedopen{0,\infty}$ it holds that $2\rho r\le\rho^2+r^2$;
 the fact that for all $z,y\in\R^{d+1}$ with $z\ne y$ it holds that
 $\#\hsset{s\in\hsbrackets{0,1}\colon\hsabs{z+s\hsparen{y-z}}^2=\rho^2}\le2$;
 the fundamental theorem of calculus;
}{that for all $z\in\R^{d+1}$ with $\hsabs{z}\le\rho$ it holds that
\begin{equation}\llabel{clamp-estimates}
 \mathfrak C\hsparen{z}=z,\qquad
 \supnorm{\mathfrak C}_\infty\le\rho,\qquad\text{and}\qquad
 \lipconstant\hsparen{\mathfrak C}\le1\dott
\end{equation}}
In the following let $\mathcal E=\hsset{b\in C\hsparen{\R^{2d+1},\R}\colon\supnorm{b}_\infty+\lipconstant\hsparen{b}<\infty}$,
for every $b\in\mathcal E$ let $\mathbf P_b\colon\R^{2d+1}\to\R$ satisfy for all $y\in\R^{2d+1}$ that
$\mathbf P_b\hsparen{y}=\E\hsbrackets{b\hsparen{y+\delta_2\mathcal G_1}}$,
let $\mathbf U\colon\mathcal E\times\Omega\to\R$ and
$\mathbf V=\hsparen{\mathbf V_1,\mathbf V_2,\mathbf V_3}\colon\mathcal E\times\Omega\to\R^d\times\R\times\R^d$
satisfy for all $b\in\mathcal E$ that
\begin{equation}\llabel{paired-observations}
 \hsparen{\mathbf U\hsparen{b},\delta_2\mathbf V\hsparen{b}}
 =\frac{1}{16d+28}\sum_{j=1}^{8d+14}\hsparen[\big]{
 b\hsparen{\delta_2\mathcal G_j}+b\hsparen{-\delta_2\mathcal G_j},
 \mathcal G_j\hsbrackets{b\hsparen{\delta_2\mathcal G_j}-b\hsparen{-\delta_2\mathcal G_j}}},
\end{equation}
and for every $t\in\hsbrackets{0,T}$, $x\in\R^d$, $z\in\R^{d+1}$ let
$\mathbf b_{t,x,z}\colon\R^{2d+1}\to\R$ satisfy for all $w=\hsparen{w_1,w_2}\in\R^d\times\R^{d+1}$ that
\begin{equation}\llabel{translated-data}
 \mathbf b_{t,x,z}\hsparen{w}=f\hsparen{t,x+w_1,\mathfrak C\hsparen{z}+w_2}\ifnocf.
\end{equation}
\cfload[.]
\startnewargseq
\argument{
 \lref{radii}; \lref{cutoff-bounds}; \lref{cutoff-modulus}; \lref{clamp-estimates}; \lref{translated-data};
 the fact that for all $t\in\hsbrackets{0,T}$ it holds that $f\hsparen{t,\cdot,\cdot}\in C^1\hsparen{\R^{2d+1},\R}$;
 the mean value theorem;
}{that for all $t\in\hsbrackets{0,T}$, $x\in\R^d$, $z,y\in\R^{d+1}$ it holds that
$\mathbf b_{t,x,z},\mathbf b_{t,x,z}-\mathbf b_{t,x,y}\in\mathcal E$,
$\supnorm{\mathbf b_{t,x,z}}_\infty\le \lambda_2$, $\lipconstant\hsparen{\mathbf b_{t,x,z}}\le\lambda_4$,
$\supnorm{\mathbf b_{t,x,z}-\mathbf b_{t,x,y}}_\infty\le\lambda_3\hsabs{z-y}$, and
\begin{equation}\llabel{translated-bounds}
 \lipconstant\hsparen{\mathbf b_{t,x,z}-\mathbf b_{t,x,y}}\le\kappa\hsabs{z-y}\dott
\end{equation}}
\argument{
 \lref{paired-observations};
 the assumption that $\mathcal G_1$, $\mathcal G_2$, \ldots, and $\mathcal G_{8d+14}$ are \iid;
 the assumption that for all $j\in\hsset{1,2,\ldots,8d+14}$ it holds that $\mathcal G_j$ is a standard normal \RV;
 the assumption that $\delta_2\in\hsopenclosed{0,1}$;
 the fact that for all $j\in\hsset{1,2,\ldots,8d+14}$, $y\in\R^{2d+1}$, $b\in\mathcal E$ it holds that
 $\mathbf P_b\hsparen{y}=\E\hsbrackets{b\hsparen{y+\delta_2\mathcal G_j}}$;
 the fact that for all $b\in\mathcal E$ it holds that $\lipconstant\hsparen{\mathbf P_b}\le\lipconstant\hsparen{b}$;
 \cref{lem:oracle:symmetric.means,lem:oracle:symmetric.moment,lem:oracle:symmetric.boundedness} in
 \cref{lem:oracle:symmetric} (applied for every $b\in\mathcal E$, $j\in\hsset{1,2,\ldots,8d+14}$ with
 $d\curvearrowleft 2d+1$, $L\curvearrowleft\lipconstant\hsparen{b}$, $s\curvearrowleft\delta_2$, $w\curvearrowleft0$,
 $f\curvearrowleft b$, $\hsparen{\Omega,\mathcal A,\Prob}\curvearrowleft\hsparen{\Omega,\mathcal A,\Prob}$,
 $G\curvearrowleft\mathcal G_j$, $\Phi\curvearrowleft\mathbf P_b$,
 $U\curvearrowleft\hsparen{b\hsparen{\delta_2\mathcal G_j}+b\hsparen{-\delta_2\mathcal G_j}}/2$,
 $V\curvearrowleft\mathcal G_j\hsbrackets{b\hsparen{\delta_2\mathcal G_j}-b\hsparen{-\delta_2\mathcal G_j}}/(2\delta_2)$
 in the notation of \cref{lem:oracle:symmetric});
}{that for all $b\in\mathcal E$ it holds that $\E\hsbrackets{\mathbf U\hsparen{b}}=\mathbf P_b\hsparen{0}$,
$\hsabs{\mathbf U\hsparen{b}}\le\supnorm{b}_\infty$,
$\E\hsbrackets{\mathbf V\hsparen{b}}=\hsparen{\grad{\mathbf P_b}}\hsparen{0}$, and
\begin{equation}\llabel{batch-bounds}
 \begin{aligned}
 \E\hsbrackets{\hsabs{\mathbf V\hsparen{b}}^2}
 &=\frac{\E\hsbrackets[\big]{\hsabs{\mathcal G_1}^2
       \hsbrackets{b\hsparen{\delta_2\mathcal G_1}-b\hsparen{-\delta_2\mathcal G_1}}^2}}{\hsparen{32d+56}\hsparen{\delta_2}^2}
   +\frac{8d+13}{8d+14}\hsabs{\hsparen{\grad{\mathbf P_b}}\hsparen{0}}^2\\
 &\le\frac{12d+19}{8d+14}\hsparen{\lipconstant\hsparen{b}}^2
 \le4\hsparen{\lipconstant\hsparen{b}}^2\dott
 \end{aligned}
\end{equation}}
In the following for every $i\in\hsset{0,1}$ let
$\mathcal H_i\colon\hsbrackets{0,T}\times\R^d\times\R^{d+1}\times\Omega\to\R^d\times\R^{d+1}$
satisfy for all $t\in\hsbrackets{0,T}$, $x\in\R^d$, $z\in\R^{d+1}$, $b\in\mathcal E$ with $b=\mathbf b_{t,x,z}$ that
\begin{equation}\llabel{observation-construction}
 \mathcal H_i\hsparen{t,x,z}=\hsparen[\big]{\mathbf V_3\hsparen{b},\hsparen[\big]{
 \mathbf U\hsparen{b}-(1-i)\hsinner{\mathbf V_3\hsparen{b},\mathfrak C_2\hsparen{z}},
 \mathbf V_1\hsparen{b}+\mathbf V_2\hsparen{b}\mathfrak C_2\hsparen{z}}}\ifnocf.
\end{equation}
\cfload[.]
\startnewargseq
\argument{
 \lref{arithmetic-clamp}; \lref{paired-observations}; \lref{translated-data}; \lref{translated-bounds};
 \lref{observation-construction};
 the fact that $\rho>0$;
 the fact that $f\in C\hsparen{\hsbrackets{0,T}\times\R^d\times\R^{d+1},\R}$;
 the assumption that $\mathcal G_1$, $\mathcal G_2$, \ldots, and $\mathcal G_{8d+14}$ are measurable;
}{that for all $i\in\hsset{0,1}$, $E\in\mathcal B\hsparen{\R^d\times\R^{d+1}}$ it holds that
\begin{equation}\llabel{observation-measurability}
 \mathcal H_i^{-1}\hsparen{E}\in\mathcal B\hsparen{\hsbrackets{0,T}\times\R^d\times\R^{d+1}}\otimes\mathcal A\dott
\end{equation}}
\argument{
 \lref{eq:spacetime:primitive}; \lref{translated-data}; \lref{translated-bounds};
 the fact that for all $y\in\R^{2d+1}$, $b\in\mathcal E$ it holds that
 $\mathbf P_b\hsparen{y}=\E\hsbrackets{b\hsparen{y+\delta_2\mathcal G_1}}$;
 the fact that $\hsparen{\mathcal G_1}_*\hsparen{\Prob}=\hsparen{\xi_1,\xi_2}_*\hsparen{\Prob}$;
}{that for all $t\in\hsbrackets{0,T}$, $x\in\R^d$, $z\in\R^{d+1}$,
$y=\hsparen{y_1,y_2}\in\R^d\times\R^{d+1}$, $b\in\mathcal E$ with $b=\mathbf b_{t,x,z}$ it holds that
\begin{equation}\llabel{observation-smoothing}
 \mathbf P_b\hsparen{y}=\Phi\hsparen{t,x+y_1,\mathfrak C\hsparen{z}+y_2}\dott
\end{equation}}
\argument{
 \lref{radii}; \lref{coefficient}; \lref{clamp-estimates}; \lref{paired-observations};
 \lref{translated-bounds}; \lref{batch-bounds}; \lref{observation-construction}; \lref{observation-smoothing};
 the fact that $\rho=1+G_0+T\lambda_2+G_1+2\lambda_2\hsparen{T/\pi}^{1/2}$;
 the fact that $c=10^6\hsparen{1+T+\lambda_1+\lambda_2+L_1+L_2+G_0+G_1}^4$;
 the fact that $\kappa\ge0$;
 the fact that for all $\omega\in\Omega$ it holds that $\mathbf U\hsparen{\cdot,\omega}$ and
 $\mathbf V\hsparen{\cdot,\omega}$ are linear;
 the chain rule; the triangle inequality; the Cauchy--Schwarz inequality;
}{that for all $i\in\hsset{0,1}$, $t\in\hsbrackets{0,T}$, $x\in\R^d$, $z,y\in\R^{d+1}$ it holds that
$\E\hsbrackets{\mathcal H_i\hsparen{t,x,z}}=H_i\hsparen{t,x,z}$,
$\LpNorm{\mathcal H_i\hsparen{t,x,z}}_{L^2\hsparen{\Prob;\R^d\times\R^{d+1}}}
\le \lambda_2+4\hsparen{1+\rho}\lambda_4\le c$, and
\begin{equation}\llabel{assembled-modulus}
 \begin{aligned}
 &\LpNorm{\mathcal H_i\hsparen{t,x,z}-\mathcal H_i\hsparen{t,x,y}}_{L^2\hsparen{\Prob;\R^d\times\R^{d+1}}}\\
 &\quad\le\hsbrackets{\lambda_3+4\lambda_4+4(1+\rho)\kappa}\hsabs{z-y}
 \le c\hsparen{1+\kappa}\hsabs{z-y}\dott
 \end{aligned}
\end{equation}}
\argument{
 \lref{cutoff}; \lref{radial-cutoff}; \lref{cutoff-product}; \lref{translated-data};
}{that for all $t\in\hsbrackets{0,T}$, $x\in\R^d$, $z\in\R^{d+1}$,
$y=\hsparen{y_1,y_2}\in\R^d\times\R^{d+1}$, $s\in\hsset{-1,1}$,
$e\in\R^{d+1}$, $q\in\R$ with $e=\mathfrak C\hsparen{z}+sy_2$ and $q=a\hsparen{\hsabs{e}^2}$ it holds that
\begin{equation}\llabel{shifted-queries}
 \mathbf b_{t,x,z}\hsparen{sy}
 =\hsbrackets{1+q^3\hsparen{-10+q\hsparen{15-6q}}}F_d\hsparen{t,x+sy_1,e}\dott
\end{equation}}
\argument{
 \cref{def:cost:register.register-selection}; \cref{def:cost:register.register-replacement};
 \cref{def:cost:register.register-arithmetic}; \cref{def:cost:register.register-instructions};
 \cref{def:cost:register.register-transition}; \cref{def:cost:register.register-programs};
 \cref{def:cost:register.register-runs};
 \cref{def:cost:register.register-input-runs}; \cref{set:cost:work.work-trace};
 \lref{cutoff}; \lref{arithmetic-clamp}; \lref{supplied-values};
 \lref{supplied-charges}; \lref{paired-observations};
 \lref{observation-construction}; \lref{shifted-queries};
 the fact that for all $q\in\R$ it holds that $\clip_{0,1}\hsparen{q}=\max\hsset{0,\min\hsset{1,q}}$;
 the fact that $U_1=\N$;
 the fact that $U_2=\hsset{x=\hsparen{x_1,\ldots,x_{2d+2}}\in\R^{2d+2}\colon x_1\in\hsbrackets{0,T}}$;
 the fact that $c\ge10^6$;
 the fact that $\mathcal D=\hsparen{\hsparen{1,2d+1,U_1,\mathbf{F}_1,\mathsf u_1},
 \hsparen{2d+2,1,U_2,\mathbf{F}_2,\mathsf u_2}}$;
 the fact that for all $P\in\mathfrak P$ with
 $\hsparen{\forall\,\omega\in\Omega\colon\#\operatorname{Run}\hsparen{P,\omega}=1}$ it holds that
 $P\in\programspace\hsparen{\Omega,\mathcal D,\coord{P}{5}}$;
 the assumption that $T\in\hsparen{0,\infty}$;
 the fact that $\min\hsset{\rho,\delta_2,\lambda_1}>0$;
}{that for all $i\in\hsset{0,1}$ there exists $\mathcal T\in\programspace\hsparen{\Omega,\mathcal D,2d+1}$ with
$\coord{\mathcal T}{3}\ge2d+2$ such that for all $t\in\hsbrackets{0,T}$, $x,p\in\R^d$, $z,q\in\R^{d+1}$,
$\omega\in\Omega$, $r\in\R^{\coord{\mathcal T}{3}}$ with $\hsparen{p,q}=\mathcal H_i\hsparen{t,x,z,\omega}$
and $r=\hsparen{t}\mathbin{\tupleconcat}x\mathbin{\tupleconcat}z\mathbin{\tupleconcat}\mathop{\tupleconcat}\nolimits_{j=1}^{\coord{\mathcal T}{3}-2d-2}\hsparen{0}$
there exists $\hsparen{\ell,\nu,V,\mu,\tau}\in\registerrun\hsparen{\mathcal T,r,\omega}$ such that for all $j\in\hsset{1,2}$ it holds that
$\operatorname{sel}_{\coord{\mathcal T}{3},2d+1}\hsparen{V\hsparen{\ell},\coord{\mathcal T}{6}}=p\mathbin{\tupleconcat}q$,
$\sum_{k=0}^{\ell-1}\mathbf1_{\hsset{\hsparen{1,j}}}\hsparen{\tau\hsparen{k}}=j\hsparen{8d+14}$, and
\begin{equation}\llabel{constructed-work}
 \begin{aligned}
 &\work\hsparen{\hsparen{\mu\hsparen{0},\mu\hsparen{1},\ldots,\mu\hsparen{\ell-1}}}\\
 &\quad=\hsparen{8d+14}\hsparen{2d+3}+\sum_{k=0}^{\ell-1}\mathbf1_{\hsset{\hsparen{0,1}}}\hsparen{\tau\hsparen{k},\mu\hsparen{k}}\\
 &\quad\le9d+8+\hsparen{8d+14}\hsbrackets{2d+1+3\hsparen{2d+1}+2\hsparen{2d+18}+4d+6}\\
 &\quad=128d^2+601d+652\le652\hsparen{d+1}^2\le c\hsparen{d+1}^2\dott
 \end{aligned}
\end{equation}}
\argument{
 \lref{observation-measurability}; \lref{assembled-modulus}; \lref{constructed-work};
}{\lref{observations}\dott}
\end{aproof}

\endgroup

\section{Work bounds and joint dimension--accuracy exponents}
\label{sec:complexity}

In this section we study how the cost of the \RLP\ method depends on the dimension $d$ and the prescribed root mean square accuracy $\varepsilon$.
In the proof of \cref{cor:cost:autonomous-explicit} below we bound the recursive estimator of the gradient lift at the last Picard step in $L^{15/8}$, using the same exponent regardless of the number of Picard steps.
Using \cref{lem:cost:median-projection} below, we derive an $L^2$ error bound for the median of independent blocks from an $L^{15/8}$ error estimate for each block before stopping and a bound on the probability that a block exceeds its budget.
In \cref{thm:cost:modular} below we show how to choose the number of Picard steps, the sample sizes, and the budget per block so that the root mean square error is at most $\varepsilon$.
For the method of \cref{thm:intro:explicit} above, we prove in \cref{thm:cost:explicit} below that, irrespective of the outcomes of the random draws, computing the first $N(\varepsilon)$ approximations requires at most $cd^2\varepsilon^{-7}$ operations in total.
In \cref{thm:spacetime} below we also treat equations in which the nonlinearity $F_d$ depends explicitly on time and space.

\begingroup
\newcommand{\finiteseed}{\cfadd{def:cost:finite-seed}finite scalar seed representation}
\renewcommand{\creflastconjunction}{, and~}
\csname @cref@compressfalse\endcsname
\makeatletter\let\th@remark\th@plain\makeatother

\begin{athm}{definition}{def:cost:operations}
We say that an operation has unit cost if and only if it is a scalar normal
or uniform draw, a scalar addition, subtraction, multiplication, division,
or comparison, or one evaluation of a supplied scalar initial-value
function or nonlinearity.
\end{athm}

\begin{athm}{definition}{def:cost:finite-seed}
Let $d\in\N$, let $\hsparen{\Omega,\mathcal F,\Prob}$ be a probability space, and let
$U\colon\R^d\times\Omega\to\R$ be measurable \cfload.
Then we say that $U$ has a finite scalar seed representation if and only if
there exist a measurable $M\colon\Omega\to\N_0$, a measurable
$\xi=\hsparen{\xi_1,\xi_2,\ldots}\colon\Omega\to\R^{\N}$, a measurable $g\colon\R^d\to\R$,
and measurable $f_m\colon\R^d\times\R^m\to\R$, $m\in\N$, such that
\begin{enumerate}[label=(\roman*)]
\item\llabel{scalar-draws} it holds for\footnote{Note that for all $a\in\R$, $s\in\hsparen{0,\infty}$,
$D\in\mathcal B\hsparen{\R}$ it holds that
$\mathcal N\hsparen{a,s^2}\hsparen{D}=\frac{1}{s\sqrt{2\pi}}\int_D e^{-\hsparen{y-a}^2/(2s^2)}\dd y$
and $\operatorname{Unif}\hsparen{\hsbrackets{a,a+s}}\hsparen{D}
=\frac{1}{s}\int_a^{a+s}\mathbf1_D\hsparen{y}\dd y$
(normal and uniform distributions).} all $j\in\N$ that
$\hsparen{\xi_j}_*\hsparen{\Prob}\in
\bigcup_{a\in\R,\,s\in\hsparen{0,\infty}}\hsset{\mathcal N\hsparen{a,s^2},\operatorname{Unif}\hsparen{\hsbrackets{a,a+s}}}$,
\item\llabel{zero-stopping} it holds that $M^{-1}\hsparen{\hsset{0}}\in\hsset{\varnothing,\Omega}$,
\item\llabel{stopping} it holds for all $m\in\N$ that
$M^{-1}\hsparen{\hsset{m}}\in\sigma\hsparen{\xi_j\colon j\in\N\cap\hsbrackets{1,m}}$,
\item\llabel{zero-output} it holds for all $x\in\R^d$, $\omega\in M^{-1}\hsparen{\hsset{0}}$ that
$U\hsparen{x,\omega}=g\hsparen{x}$, and
\item\llabel{output} it holds for all $m\in\N$, $x\in\R^d$, $\omega\in M^{-1}\hsparen{\hsset{m}}$ that
$U\hsparen{x,\omega}=f_m\hsparen{x,\hsparen{\xi_1\hsparen{\omega},\xi_2\hsparen{\omega},\ldots,\xi_m\hsparen{\omega}}}$.
\end{enumerate}
\cfout
\end{athm}

\begin{athm}{setting}{set:cost:context}
Assume \cref{set:rec:scheme}, let $p\in\mathsf{Procedure}$ satisfy $\mathsf{Seed}_p=\Omega$,
$\mathsf{Dim}_p=2d+1$, $\mathsf{OutDim}_p=2d+2$, and
\begin{equation}\llabel{root-input}
 \mathsf{Input}_p=\hsset{\hsparen{t}\mathbin{\tupleconcat}x\mathbin{\tupleconcat}e\colon
 \hsparen{t,x,e}\in\hsbrackets{0,T}\times\R^d\times\R^d},
\end{equation}
let $\mathcal I$ be a set, assume $\mathsf{Oracle}_p\subseteq\hsset{8,9,10,11}\times\mathcal I$,
assume for all $\beta=\hsparen{\beta_1,\beta_2}\in\mathsf{Oracle}_p$ with $\beta_1\in\hsset{8,9,10}$ that
$\mathsf{width}_{\hsparen{p,\beta}}=1$ and
$\forall\,\hsparen{\omega,y}\in\Omega\times\mathsf{domain}_{\hsparen{p,\beta}}\colon
\mathsf{tariff}_{\hsparen{p,\beta}}\hsparen{\omega,y}=1$,
for every $\beta=\hsparen{\beta_1,\beta_2}\in\mathsf{Oracle}_p\cap\hsparen{\hsset{8,9}\times\mathcal I}$,
$y\in\mathsf{domain}_{\hsparen{p,\beta}}$ let $\mu_{\beta,y}\in\R$, $\delta_{\beta,y}\in\hsparen{0,\infty}$,
assume that $\mathsf{value}_{\hsparen{p,\beta}}\hsparen{\cdot,y}$ is measurable, and assume
\begin{equation}\llabel{scalar-draw-laws}
 \hsparen{\mathsf{value}_{\hsparen{p,\beta}}\hsparen{\cdot,y}}_*\hsparen{\Prob}=
 \begin{cases}
 \mathcal N\hsparen{\mu_{\beta,y},\hsparen{\delta_{\beta,y}}^2}&\colon \beta_1=8\\
 \operatorname{Unif}\hsparen{\hsbrackets{\mu_{\beta,y},\mu_{\beta,y}+\delta_{\beta,y}}}&\colon \beta_1=9,
 \end{cases}
\end{equation}
for every $\beta=\hsparen{\beta_1,\beta_2}\in\mathsf{Oracle}_p\cap\hsparen{\hsset{10}\times\mathcal I}$ let
$f_\beta\colon\mathsf{domain}_{\hsparen{p,\beta}}\to\R$ satisfy for all
$y\in\mathsf{domain}_{\hsparen{p,\beta}}$, $\omega\in\Omega$ that
$\mathsf{value}_{\hsparen{p,\beta}}\hsparen{\omega,y}=f_\beta\hsparen{y}$,
assume for all $\alpha=\hsparen{\alpha_1,\alpha_2,\alpha_3,\alpha_4}\in\hsbrackets{0,T}\times\R^d\times\R^d\times\hsparen{\Omega\backslash N}$ that $\mathsf{length}_p\hsparen{\hsparen{\alpha_1}\mathbin{\tupleconcat}\alpha_2\mathbin{\tupleconcat}\alpha_3,\alpha_4}<\infty$,
assume for all $\alpha=\hsparen{\alpha_1,\alpha_2,\alpha_3,\alpha_4}\in \hsbrackets{0,T}\times\R^d\times\R^d\times\Omega$ with $\mathsf{length}_p\hsparen{\hsparen{\alpha_1}\mathbin{\tupleconcat}\alpha_2\mathbin{\tupleconcat}\alpha_3,\alpha_4}<\infty$ that
\begin{equation}\llabel{root-output}
 \mathsf{Result}_p\hsparen{\hsparen{\alpha_1}\mathbin{\tupleconcat}\alpha_2\mathbin{\tupleconcat}\alpha_3,\alpha_4}
 =Y_n^{\hsparen{0}}\hsparen{\alpha_1,\alpha_2,\alpha_4}
 \mathbin{\tupleconcat}Z_n^{\hsparen{0}}\hsparen{\alpha_1,\alpha_2,\alpha_3,\alpha_4},
\end{equation}
let $\mathbf{b}\colon\mathsf{State}_p\to\hsset{\varnothing}\cup\hsparen{\Theta\times\hsclosedopen{0,\infty}}$ be a function,
for every $\alpha=\hsparen{\alpha_1,\alpha_2,\alpha_3,\alpha_4}\in \hsbrackets{0,T}\times\R^d\times\R^d\times\Omega$, $k\in\N_0$ let
$\gamma_{\alpha,k}=\mathbf{b}\hsparen{\mathsf{path}_p\hsparen{\hsparen{\alpha_1}\mathbin{\tupleconcat}\alpha_2\mathbin{\tupleconcat}\alpha_3,\alpha_4,k}}$,
for every $\alpha=\hsparen{\alpha_1,\alpha_2,\alpha_3,\alpha_4}\in \hsbrackets{0,T}\times\R^d\times\R^d\times\Omega$ let $\mathfrak r_\alpha=\hsparen{\mathfrak r_{\alpha,0},\mathfrak r_{\alpha,1},\ldots}\in\hsparen{\N_0}^{\N_0}$
satisfy for all $i\in\N$ that $\mathfrak r_{\alpha,0}=0$ and
\begin{equation}\llabel{block-boundaries}
 \mathfrak r_{\alpha,i}=\min\hsparen[\big]{\hsset{\mathsf{length}_p\hsparen{\hsparen{\alpha_1}\mathbin{\tupleconcat}\alpha_2\mathbin{\tupleconcat}\alpha_3,\alpha_4}}
 \cup\hsset{k\in\N\colon\hsparen{\mathfrak r_{\alpha,i-1}<k}\land\hsparen{\gamma_{\alpha,k}\ne\varnothing}}},
\end{equation}
for every $\alpha\in \hsbrackets{0,T}\times\R^d\times\R^d\times\Omega$, $i\in\N$ let $\vartheta_{\alpha,i}\in\Theta$, $\kappa_{\alpha,i}\in\R$,
assume for all $\alpha=\hsparen{\alpha_1,\alpha_2,\alpha_3,\alpha_4}\in \hsbrackets{0,T}\times\R^d\times\R^d\times\Omega$, $i\in\N$ with $\mathfrak r_{\alpha,i-1}<\mathsf{length}_p\hsparen{\hsparen{\alpha_1}\mathbin{\tupleconcat}\alpha_2\mathbin{\tupleconcat}\alpha_3,\alpha_4}$ that
\begin{equation}\llabel{block-work}
 \hsparen{\vartheta_{\alpha,i},\kappa_{\alpha,i}}=\gamma_{\alpha,\mathfrak r_{\alpha,i-1}}
 \qquad\text{and}\qquad
 \sum_{k=\mathfrak r_{\alpha,i-1}}^{\mathfrak r_{\alpha,i}-1}\mathsf{fee}_p\hsparen{\hsparen{\alpha_1}\mathbin{\tupleconcat}\alpha_2\mathbin{\tupleconcat}\alpha_3,\alpha_4,k}\le\kappa_{\alpha,i},
\end{equation}
let $\mathsf{Plan}\colon \hsbrackets{0,T}\times\R^d\times\R^d\times\Omega\to\hsparen{\hsparen{\Theta\cup\hsset{\varnothing}}\times\hsclosedopen{0,\infty}}^\N$ satisfy for all $\alpha=\hsparen{\alpha_1,\alpha_2,\alpha_3,\alpha_4}\in \hsbrackets{0,T}\times\R^d\times\R^d\times\Omega$, $i\in\N$ that
\begin{equation}\llabel{schedule-entry}
 \coord{\mathsf{Plan}\hsparen{\alpha}}{i}=
 \begin{cases}
 \hsparen{\vartheta_{\alpha,i},\kappa_{\alpha,i}}&\colon \mathfrak r_{\alpha,i-1}<\mathsf{length}_p\hsparen{\hsparen{\alpha_1}\mathbin{\tupleconcat}\alpha_2\mathbin{\tupleconcat}\alpha_3,\alpha_4}\\
 \hsparen{\varnothing,0}&\colon \mathfrak r_{\alpha,i-1}=\mathsf{length}_p\hsparen{\hsparen{\alpha_1}\mathbin{\tupleconcat}\alpha_2\mathbin{\tupleconcat}\alpha_3,\alpha_4},
 \end{cases}
\end{equation}
assume for all $\alpha=\hsparen{\alpha_1,\alpha_2,\alpha_3,\alpha_4}\in \hsbrackets{0,T}\times\R^d\times\R^d\times\Omega$ with $\mathsf{length}_p\hsparen{\hsparen{\alpha_1}\mathbin{\tupleconcat}\alpha_2\mathbin{\tupleconcat}\alpha_3,\alpha_4}<\infty$ that
\begin{equation}\llabel{execution-work}
 \begin{split}
 \work\hsparen{\hsparen{-1,\hsparen{p,\hsparen{\alpha_1}\mathbin{\tupleconcat}\alpha_2\mathbin{\tupleconcat}\alpha_3,\alpha_4}}}
 &=\sum_{k=0}^{\mathsf{length}_p\hsparen{\hsparen{\alpha_1}\mathbin{\tupleconcat}\alpha_2\mathbin{\tupleconcat}\alpha_3,\alpha_4}-1}
 \mathsf{fee}_p\hsparen{\hsparen{\alpha_1}\mathbin{\tupleconcat}\alpha_2\mathbin{\tupleconcat}\alpha_3,\alpha_4,k}\\
 &\le\sum_{i=1}^{\infty}\coord{\coord{\mathsf{Plan}\hsparen{\alpha}}{i}}{2},
 \end{split}
\end{equation}
let $\mathcal R\colon\Omega\to\R^\N$ be measurable,
let $\mathcal T\colon\R^\N\to\hsparen{\hsparen{\Theta\cup\hsset{\varnothing}}\times\hsclosedopen{0,\infty}}^\N$ satisfy for all
$D\in\hsparen{\mathcal P\hsparen{\Theta\cup\hsset{\varnothing}}\otimes\mathcal B\hsparen{\hsclosedopen{0,\infty}}}^{\otimes\N}$ that
$\mathcal T^{-1}\hsparen{D}\in\mathcal B\hsparen{\R}^{\otimes\N}$,
and assume for all $\alpha=\hsparen{\alpha_1,\alpha_2,\alpha_3,\alpha_4}
\in\hsopenclosed{0,T}\times\R^d\times\R^d\times\Omega$ that
\begin{equation}\llabel{schedule}
 \mathsf{Plan}\hsparen{\alpha}=\mathcal T\hsparen{\mathcal R\hsparen{\alpha_4}}\ifnocf.
\end{equation}
\cfload[.]
\end{athm}

\subsection{Expected work before truncation}

\begin{athm}{lemma}{lem:cost:base}
Assume \cref{set:cost:work}, let $Q\in\hsclosedopen{0,\infty}$, $d,n\in\N$,
$\lambda=\hsparen{\lambda_1,\ldots,\lambda_n}\in\hsclosedopen{0,\infty}^n$,
let $J\subseteq\hsset{j\in\hsset{1,2,\ldots,n}\colon\lambda_j=0}$ satisfy
$\#J\le\hsceil{Q\hsparen{d+1}}$,
and assume $\work\hsparen{\lambda}\le Q\hsparen{d+1}^2+29\hsparen{d+1}$ \cfload.
Then
\begin{equation}\llabel{eq:cost:base}
 \begin{split}
 \work\hsparen[\big]{\hsparen{\lambda_1+\mathbf1_J\hsparen{1},\ldots,\lambda_n+\mathbf1_J\hsparen{n}}}
 &=\work\hsparen{\lambda}+(\#J)
 \le\hsparen{2Q+30}\hsparen{d+1}^2\ifnocf.
 \end{split}
\end{equation}
\cfout[.]
\end{athm}
\begin{aproof}
\argument{
 \cref{set:cost:work.work-trace};
 the fact that $\sum_{j=1}^n\mathbf1_J\hsparen{j}=\#J$;
 the assumption that $\work\hsparen{\lambda}\le Q\hsparen{d+1}^2+29\hsparen{d+1}$;
 the assumption that $\#J\le\hsceil{Q\hsparen{d+1}}$;
 the fact that $\hsceil{Q\hsparen{d+1}}\le Q\hsparen{d+1}+1$;
 the fact that $1\le d+1\le\hsparen{d+1}^2$;
}{\lref{eq:cost:base}\dott}
\end{aproof}

\begin{athm}{proposition}{prop:cost:tree}
Assume \cref{set:cost:context}, let $D\in\hsclosedopen{1,\infty}$, $L\in\hsclosedopen{K,\infty}$,
$q=1/2-\theta/(32n)$,
$c=\hsparen{10^6/\theta}^{4/(1-\theta)}\in\R$, let $m\in\N$ satisfy
\begin{equation}\llabel{replica-limit}
 m=\hsfloor[\bigg]{\frac{\theta c}{128} n^{1/(1-\theta)}\hsparen{1+LA_2}^{(2-\theta)/(1-\theta)}},
\end{equation}
for every $\vartheta\in\Theta$ let $S^\vartheta\colon\Omega\to\N$ satisfy for all $\omega\in\Omega$ that
\begin{equation}\llabel{level-sum}
 S^\vartheta\hsparen{\omega}
 =\sum_{i=1}^m 2^{\max\hsset{\ell\in\N_0\colon\xi_{i,1}^{\hsparen{\vartheta,1}}\hsparen{\omega}\le q^\ell}},
\end{equation}
for every $k\in\hsset{0,1,\ldots,n}$ let $J_k\colon\Omega\to\mathcal P\hsparen{\Theta}$ be a function,
assume for all $\omega\in\Omega$, $k\in\hsset{0,1,\ldots,n-1}$ that $J_0\hsparen{\omega}=\hsset{\hsparen{0}}$ and
\begin{equation}\llabel{generations}
 J_{k+1}\hsparen{\omega}=\bigcup_{\vartheta\in J_k\hsparen{\omega}}
 \hsparen[\big]{\hsset{\hsparen{\vartheta,2}}\cup
 \hsset{\hsparen{\vartheta,1,0,i}\colon i\in\N\cap\hsbrackets{1,2S^\vartheta\hsparen{\omega}}}},
\end{equation}
for every $i\in\N$ let $a_i\colon\R^\N\to\Theta\cup\hsset{\varnothing}$ and
$b_i\colon\R^\N\to\hsclosedopen{0,\infty}$ satisfy for all $z\in\R^\N$ that
$\hsparen{a_i\hsparen{z},b_i\hsparen{z}}=\coord{\mathcal T\hsparen{z}}{i}$,
assume for all $\omega\in\Omega$ that there exists
$h\colon\hsset{i\in\N\colon a_i\hsparen{\mathcal R\hsparen{\omega}}\ne\varnothing}\to\Theta$
such that for all $\vartheta\in\Theta$ it holds that
\begin{equation}\llabel{node-charges}
 \sum_{i\in h^{-1}\hsparen{\hsset{\vartheta}}}
 \max\hsset{1,b_i\hsparen{\mathcal R\hsparen{\omega}}}
 \le96D S^\vartheta\hsparen{\omega}\,\mathbf1_{\cup_{k=0}^n J_k\hsparen{\omega}}\hsparen{\vartheta},
\end{equation}
and assume for all $x,e\in\R^d$, $\omega\in\Omega$ that
$\work\hsparen{\hsparen{-1,\hsparen{p,\hsparen{0}\mathbin{\tupleconcat}x\mathbin{\tupleconcat}e,\omega}}}\le32D$ \cfload.
Then there exists a measurable $\psi\colon\R^\N\to\hsclosedopen{0,\infty}$ such that
\begin{enumerate}[label=(\roman*)]
\item\llabel{charge} it holds for all $t\in\hsbrackets{0,T}$, $x,e\in\R^d$, $\omega\in\Omega$ that
\begin{equation}\llabel{root-bound}
 \max\hsset[\bigg]{\work\hsparen{\hsparen{-1,\hsparen{p,\hsparen{t}\mathbin{\tupleconcat}x\mathbin{\tupleconcat}e,\omega}}},
 \sum_{i=1}^\infty b_i\hsparen{\mathcal R\hsparen{\omega}}}
 \le\psi\hsparen{\mathcal R\hsparen{\omega}}
\end{equation}
and
\item\llabel{expectation} it holds that
$\E\hsbrackets{\psi\hsparen{\mathcal R}}\le48D\hsbrackets{c \hsparen{n\hsparen{1+LA_2}}^{(2-\theta)/(1-\theta)}}^{n+1}$.
\end{enumerate}
\cfout
\end{athm}
\begin{aproof}
Throughout this proof let $\beta=m\hsparen{1-q}/\hsparen{1-2q}$,
let $\Psi\colon\R^\N\to\hsbrackets{0,\infty}$ satisfy for all $z\in\R^\N$ that $\Psi\hsparen{z}=\sum_{i=1}^\infty b_i\hsparen{z}$,
and for every $k\in\hsset{0,1,\ldots,n}$, $\vartheta\in\Theta$ let $E_{k,\vartheta}=\hsset{\omega\in\Omega\colon\vartheta\in J_k\hsparen{\omega}}$ \cfload.
\startnewargseq
\argument{
 \lref{level-sum};
 the assumption that for all $\vartheta\in\Theta$, $i\in\N$ it holds that
 $\xi_{i,1}^{\hsparen{\vartheta,1}}$ is uniformly distributed on $\hsparen{0,1}$;
}{that for all $\vartheta\in\Theta$ it holds that
\begin{equation}\llabel{level-mean}
 \E\hsbrackets{S^\vartheta}=m\hsparen{1-q}\sum_{\ell=0}^\infty\hsparen{2q}^\ell=\beta\dott
\end{equation}}
\argument{
 \cref{set:analytic:seeds.extensions};
 \lref{level-sum}; \lref{generations};
 the assumption that $\xi_{i,1}^\eta$, $\hsparen{\eta,i}\in\Theta\times\N$, are independent;
 the fact that for all $k\in\hsset{0,1,\ldots,n}$, $\vartheta\in\Theta$ it holds that
 $E_{k,\vartheta}\in
 \sigma\hsparen{\xi_{i,1}^{\hsparen{\eta,1}}\colon i\in\N,\ \eta\in\Theta,\
 \vartheta\in\mathfrak T_\eta\backslash\hsset{\eta}}$;
 \lref{level-mean};
}{that for all $k\in\hsset{0,1,\ldots,n}$, $\vartheta\in\Theta$ it holds that
\begin{equation}\llabel{visited-charge}
 \E\hsbrackets{\mathbf1_{E_{k,\vartheta}}S^\vartheta}
 =\beta\Prob\hsparen{E_{k,\vartheta}}\dott
\end{equation}}
\argument{
 \lref{generations}; \lref{visited-charge};
 the fact that for all $\omega\in\Omega$, $k\in\hsset{0,1,\ldots,n-1}$ it holds that
 $\#\hsparen{J_{k+1}\hsparen{\omega}}=\sum_{\vartheta\in J_k\hsparen{\omega}}\hsparen{1+2S^\vartheta\hsparen{\omega}}$;
 Tonelli's theorem;
}{that $\sum_{\vartheta\in\Theta}\Prob\hsparen{E_{0,\vartheta}}=1$ and that for all $k\in\hsset{0,1,\ldots,n-1}$ it holds that
\begin{equation}\llabel{generation-mean}
 \sum_{\vartheta\in\Theta}\Prob\hsparen{E_{k+1,\vartheta}}
 =\hsparen{1+2\beta}\sum_{\vartheta\in\Theta}\Prob\hsparen{E_{k,\vartheta}}\dott
\end{equation}}
\argument{
 \cref{set:cost:context.schedule-entry}; \cref{set:cost:context.schedule};
 \lref{level-sum}; \lref{generations}; \lref{node-charges};
 the fact that for all $k\in\hsset{0,1,\ldots,n}$, $\omega\in\Omega$ it holds that $\#\hsparen{J_k\hsparen{\omega}}<\infty$;
}{that for all $\omega\in\Omega$ it holds that
 $\#\hsset{i\in\N\colon a_i\hsparen{\mathcal R\hsparen{\omega}}\ne\varnothing}<\infty$ and
\begin{equation}\llabel{schedule-majorant}
 \Psi\hsparen{\mathcal R\hsparen{\omega}}\le96D\sum_{k=0}^n\sum_{\vartheta\in J_k\hsparen{\omega}}S^\vartheta\hsparen{\omega}<\infty\dott
\end{equation}}
In the following let $\psi\colon\R^\N\to\hsclosedopen{0,\infty}$ satisfy for all $z\in\R^\N$ that
\begin{equation}\llabel{charge-function}
 \psi\hsparen{z}=
 \begin{cases}
 \max\hsset{32D,\Psi\hsparen{z}}&\colon \Psi\hsparen{z}<\infty\\
 32D&\colon \Psi\hsparen{z}=\infty
 \end{cases}
 \ifnocf.
\end{equation}
\cfload[.]
\startnewargseq
\argument{
 \lref{charge-function};
 the assumption that $\mathcal T$ is measurable;
 the fact that for all $i\in\N$, $z\in\R^\N$ it holds that $b_i\hsparen{z}=\coord{\coord{\mathcal T\hsparen{z}}{i}}{2}$;
}{that $\psi$ is measurable\dott}
\startnewargseq
\argument{
 \cref{set:cost:context.block-boundaries}; \cref{set:cost:context.schedule-entry};
 \cref{set:cost:context.execution-work}; \cref{set:cost:context.schedule};
 \lref{schedule-majorant}; \lref{charge-function};
 the assumption that for all $x,e\in\R^d$, $\omega\in\Omega$ it holds that
 $\work\hsparen{\hsparen{-1,\hsparen{p,\hsparen{0}\mathbin{\tupleconcat}x\mathbin{\tupleconcat}e,\omega}}}\le32D$;
}{\cref{prop:cost:tree.charge}\dott}
\startnewargseq
\argument{
 \lref{visited-charge}; \lref{generation-mean}; \lref{schedule-majorant}; \lref{charge-function};
 Tonelli's theorem;
}{that
\begin{equation}\llabel{summed-work}
 \E\hsbrackets{\psi\hsparen{\mathcal R}}
 \le32D+96D\beta\sum_{k=0}^n\hsparen{1+2\beta}^k
 =32D+48D\hsbrackets{\hsparen{1+2\beta}^{n+1}-1}\dott
\end{equation}}
\argument{
 \lref{replica-limit}; \lref{summed-work};
 the fact that $1+2\beta\le1+32mn/\theta\le c\hsparen{n\hsparen{1+LA_2}}^{(2-\theta)/(1-\theta)}$;
}{\cref{prop:cost:tree.expectation}\dott}
\end{aproof}

\begin{athm}{proposition}{prop:cost:modulus-tree}
Assume \cref{set:cost:context}, let $D\in\hsclosedopen{1,\infty}$, $L\in\hsclosedopen{K,\infty}$,
let $q=1/2-\hsparen{32n}^{-1}\theta$, let $c\in\hsparen{0,\infty}$, $r\in\N$ satisfy
\begin{equation}\llabel{calibration}
 c=\hsbrackets[\bigg]{\hsparen[\bigg]{\frac{10^6}{\theta}}^4\hsparen{1+LA_2}^{2-\theta}}^{1/(1-\theta)}
 \qquad\text{and}\qquad
 r=\hsceil[\Bigg]{\hsbrackets[\bigg]{\frac{8e^2n}{\theta\ln2}\hsparen{6+24LA_2}^{2-\theta}}^{1/(1-\theta)}},
\end{equation}
for every $u\in\N$, $\vartheta\in\Theta$ let $S_u^\vartheta\colon\Omega\to\N$ and
$\mathcal U_u^\vartheta\colon\Omega\to\mathcal P\hsparen{\Theta}$ satisfy for all $\omega\in\Omega$ that
\begin{equation}\llabel{replica-levels}
 S_u^\vartheta\hsparen{\omega}
 =\sum_{i=1}^u 2^{\max\hsset{\ell\in\N_0\colon\xi_{i,1}^{\vartheta\mathbin{\tupleconcat}\hsparen{1}}\hsparen{\omega}\le q^\ell}}
\end{equation}
\begin{equation}\llabel{children}
 \text{and}\qquad \mathcal U_u^\vartheta\hsparen{\omega}
 =\hsset{\vartheta\mathbin{\tupleconcat}\hsparen{2}}\cup
 \hsset{\vartheta\mathbin{\tupleconcat}\hsparen{1,0,i}\colon i\in\N\cap\hsbrackets{1,2S_u^\vartheta\hsparen{\omega}}},
\end{equation}
for every $k\in\hsset{0,1,\ldots,n}$ let $J_k\colon\N\times\Omega\to\mathcal P\hsparen{\Theta}$
satisfy for all $u\in\N$, $\omega\in\Omega$ that
\begin{equation}\llabel{paths}
 J_k\hsparen{u,\omega}
 =\hsset[\Bigg]{v\in\Theta\colon
 \hsbrackets[\Bigg]{\begin{aligned}
 &\exists\,v_0,v_1,\ldots,v_k\in\Theta\colon
 \hsparen{v_0=\hsparen{0}}\land\hsparen{v_k=v}\\
 &{}\land\hsparen[\big]{\forall\,j\in\N_0\cap\hsclosedopen{0,k}\colon
 v_{j+1}\in\mathcal U_u^{v_j}\hsparen{\omega}}
 \end{aligned}}},
\end{equation}
for every $i\in\N$ let $a_i\colon\R^\N\to\Theta\cup\hsset{\varnothing}$ and
$b_i\colon\R^\N\to\hsclosedopen{0,\infty}$ satisfy for all $z\in\R^\N$ that
$\hsparen{a_i\hsparen{z},b_i\hsparen{z}}=\coord{\mathcal T\hsparen{z}}{i}$,
assume for all $\omega\in\Omega$ that there exists
$h\colon\hsset{i\in\N\colon a_i\hsparen{\mathcal R\hsparen{\omega}}\ne\varnothing}
\to\bigcup_{k=0}^n J_k\hsparen{r,\omega}$ such that for all $\vartheta\in\Theta$ it holds that
\begin{equation}\llabel{local-charges}
 \sum_{i\in h^{-1}\hsparen{\hsset{\vartheta}}}\max\hsset{1,b_i\hsparen{\mathcal R\hsparen{\omega}}}
 \le D\hsparen{32+56S_r^\vartheta\hsparen{\omega}},
\end{equation}
and assume for all $x,e\in\R^d$, $\omega\in\Omega$ that
$\work\hsparen{\hsparen{-1,\hsparen{p,\hsparen{0}\mathbin{\tupleconcat}x\mathbin{\tupleconcat}e,\omega}}}\le32D$ \cfload.
Then there exists a $\mathcal B\hsparen{\R}^{\otimes\N}$-measurable $\psi\colon\R^\N\to\hsclosedopen{0,\infty}$ such that
\begin{enumerate}[label=(\roman*)]
\item\llabel{charge} it holds for all $t\in\hsbrackets{0,T}$, $x,e\in\R^d$, $\omega\in\Omega$ that
$\work\hsparen{\hsparen{-1,\hsparen{p,\hsparen{t}\mathbin{\tupleconcat}x\mathbin{\tupleconcat}e,\omega}}}
\le\psi\hsparen{\mathcal R\hsparen{\omega}}$ and
\item\llabel{expectation} it holds that
$\E\hsbrackets{\psi\hsparen{\mathcal R}}\le48D\hsbrackets{cn^{(2-\theta)/(1-\theta)}}^{n+1}$.
\end{enumerate}
\cfout
\end{athm}
\begin{aproof}
Throughout this proof let $m=\hsfloor{\theta c n^{1/(1-\theta)}/128}$ \cfload.
\startnewargseq
\argument{
 \lref{calibration};
 the assumption that $n\in\N$;
 the assumption that $\theta\in\hsparen{0,1}$;
 the assumption that $A_2\in\hsclosedopen{1,\infty}$;
 the fact that $L\ge0$;
 the fact that $6+24LA_2\le24\hsparen{1+LA_2}$;
 the fact that for all $z\in\hsclosedopen{1,\infty}$ it holds that $\hsceil{z}\le2z$;
 the fact that $\hsparen{256/\theta}^{1-\theta}24^{2-\theta}\hsparen{100/\theta}\le\hsparen{10^6/\theta}^4$;
}{that
\begin{equation}\llabel{replica-bound}
 r\le2\hsbrackets[\bigg]{\frac{100n}{\theta}24^{2-\theta}\hsparen{1+LA_2}^{2-\theta}}^{1/(1-\theta)}
 \le\frac{\theta c}{128}n^{1/(1-\theta)}
 \qquad\text{and}\qquad 1\le r\le m\dott
\end{equation}}
\argument{
 \lref{replica-levels}; \lref{children}; \lref{paths}; \lref{replica-bound};
}{that for all $\omega\in\Omega$, $\vartheta\in\Theta$ it holds that
$1\le S_r^\vartheta\hsparen{\omega}\le S_m^\vartheta\hsparen{\omega}$, that for all $\omega\in\Omega$ it holds that
$\bigcup_{k=0}^n J_k\hsparen{r,\omega}\subseteq\bigcup_{k=0}^n J_k\hsparen{m,\omega}$, and that
for all $\omega\in\Omega$, $k\in\N_0\cap\hsclosedopen{0,n}$ it holds that
$J_0\hsparen{m,\omega}=\hsset{\hsparen{0}}$ and
\begin{equation}\llabel{generations}
 J_{k+1}\hsparen{m,\omega}=\bigcup_{\eta\in J_k\hsparen{m,\omega}}\mathcal U_m^\eta\hsparen{\omega}\dott
\end{equation}}
\argument{
 \lref{local-charges};
 the fact that for all $\omega\in\Omega$, $\vartheta\in\Theta$ it holds that $1\le S_r^\vartheta\hsparen{\omega}\le S_m^\vartheta\hsparen{\omega}$;
 the fact that for all $\omega\in\Omega$ it holds that
 $\bigcup_{k=0}^n J_k\hsparen{r,\omega}\subseteq\bigcup_{k=0}^n J_k\hsparen{m,\omega}$;
}{that for all $\omega\in\Omega$ there exists
$h\colon\hsset{i\in\N\colon a_i\hsparen{\mathcal R\hsparen{\omega}}\ne\varnothing}\to\Theta$
such that for all $\vartheta\in\Theta$ it holds that
\begin{equation}\llabel{enlarged-local-charges}
 \sum_{i\in h^{-1}\hsparen{\hsset{\vartheta}}}\max\hsset{1,b_i\hsparen{\mathcal R\hsparen{\omega}}}
 \le96D S_m^\vartheta\hsparen{\omega}\,\mathbf1_{\cup_{k=0}^n J_k\hsparen{m,\omega}}\hsparen{\vartheta}\dott
\end{equation}}
\argument{
 \lref{calibration}; \lref{replica-levels}; \lref{children};
 \lref{replica-bound}; \lref{generations}; \lref{enlarged-local-charges};
 the fact that $m=\hsfloor{\theta c n^{1/(1-\theta)}/128}$;
 the assumption that for all $x,e\in\R^d$, $\omega\in\Omega$ it holds that
 $\work\hsparen{\hsparen{-1,\hsparen{p,\hsparen{0}\mathbin{\tupleconcat}x\mathbin{\tupleconcat}e,\omega}}}\le32D$;
 \cref{prop:cost:tree.charge,prop:cost:tree.expectation} in \cref{prop:cost:tree}
 (applied with $D\curvearrowleft D$, $L\curvearrowleft L$, $q\curvearrowleft q$,
 $c\curvearrowleft\hsparen{10^6/\theta}^{4/(1-\theta)}$, $m\curvearrowleft m$,
 $\hsparen{S^\vartheta}_{\vartheta\in\Theta}\curvearrowleft\hsparen{S_m^\vartheta}_{\vartheta\in\Theta}$,
 $\hsparen{J_k}_{k\in\hsset{0,1,\ldots,n}}\curvearrowleft
 \hsparen{\Omega\ni\omega\mapsto J_k\hsparen{m,\omega}\in\mathcal P\hsparen{\Theta}}_{k\in\hsset{0,1,\ldots,n}}$,
 $\hsparen{a_i,b_i}_{i\in\N}\curvearrowleft\hsparen{a_i,b_i}_{i\in\N}$
 in the notation of \cref{prop:cost:tree});
}{\cref{prop:cost:modulus-tree.charge,prop:cost:modulus-tree.expectation}\dott}
\end{aproof}

\subsection{Capped block means and a terminal median}

\begin{athm}{lemma}{lem:cost:median-projection}
Let $\hsparen{\Omega,\mathcal F,\Prob}$ be a probability space, let
$A\in\hsparen{0,\infty}$, $p\in\hsparen{1,\infty}$, $h\in\hsset{3,5,7,\ldots}$,
$\vartheta\in\hsbrackets{-A,A}$, $v,\alpha\in\hsclosedopen{0,\infty}$,
$\delta\in\hsopenclosed{0,A}$, $\varphi\in\hsset{\mathrm{id}_{\R},\clip_{-A,A}}$,
for every $i\in\hsset{1,2,\ldots,h}$ let $E_i\in\mathcal F$, let $V_i\colon\Omega\to\R$ be a \RV,
and let $X_i\colon\Omega\to\R$ satisfy $X_i=V_i\mathbf1_{\Omega\backslash E_i}$,
assume for all $i\in\hsset{1,2,\ldots,h}$ that
$\LpNorm{V_i-\vartheta}_{L^p\hsparen{\Prob;\R}}\le v$ and $\Prob\hsparen{E_i}\le\alpha$,
assume that $\hsparen{V_i,\mathbf1_{E_i}}$, $i\in\hsset{1,2,\ldots,h}$, are independent,
and\footnote{Note that for all $z_1,z_2,\ldots,z_h\in\R$ it holds that
$\operatorname{median}\hsparen{z_1,z_2,\ldots,z_h}
=\min_{J\subseteq\hsset{1,2,\ldots,h},\,2\hsparen{\#J}=h+1}\max_{i\in J}z_i$ (median).}
let $M\colon\Omega\to\R$ satisfy
$M=\varphi\hsparen{\operatorname{median}\hsparen{X_1,X_2,\ldots,X_h}}$ \cfload.
Then
\begin{equation}\llabel{eq:cost:median-projection}
 \LpNorm{M-\vartheta}_{L^2\hsparen{\Prob;\R}}^2
 \le\delta^2+2^hA^2\hsparen[\bigg]{\frac{v^p}{\delta^p}+\alpha}^{(h+1)/2}
 +\frac{2^{h+2}v^{p(h+1)/2}}{\hsbrackets{p\hsparen{h+1}-4}A^{p(h+1)/2-2}}\ifnocf.
\end{equation}
\cfout[.]
\end{athm}
\begin{aproof}
\argument{
 the fact that for all $i\in\hsset{1,2,\ldots,h}$ it holds that $X_i=V_i\mathbf1_{\Omega\backslash E_i}$;
 the assumption that $\varphi\in\hsset{\mathrm{id}_{\R},\clip_{-A,A}}$;
 the fact that $M=\varphi\hsparen{\operatorname{median}\hsparen{X_1,X_2,\ldots,X_h}}$;
 the fact that for all $z=\hsparen{z_1,\ldots,z_h}\in\R^h$ it holds that
 $\operatorname{median}\hsparen{z}=\min_{J\subseteq\hsset{1,2,\ldots,h},\,2\hsparen{\#J}=h+1}\max_{i\in J}z_i$;
}{that for all $i\in\hsset{1,2,\ldots,h}$, $B\in\mathcal B\hsparen{\R}$ it holds that
$\hsparen{X_i}^{-1}\hsparen{B}\in\mathcal F$ and $M^{-1}\hsparen{B}\in\mathcal F$\dott}
\argument{
 the fact that for all $i\in\hsset{1,2,\ldots,h}$ it holds that $X_i=V_i\mathbf1_{\Omega\backslash E_i}$;
 the fact that for all $i\in\hsset{1,2,\ldots,h}$, $B\in\mathcal B\hsparen{\R}$ it holds that
 $\hsparen{X_i}^{-1}\hsparen{B}\in\mathcal F$;
 the assumption that for all $i\in\hsset{1,2,\ldots,h}$ it holds that $\LpNorm{V_i-\vartheta}_{L^p\hsparen{\Prob;\R}}\le v$
 and $\Prob\hsparen{E_i}\le\alpha$;
 the assumption that $\vartheta\in\hsbrackets{-A,A}$;
 Markov's inequality;
}{that for all $i\in\hsset{1,2,\ldots,h}$, $t\in\hsparen{0,\infty}$ it holds that
\begin{equation}\llabel{block-tail}
 \begin{aligned}
 \Prob\hsparen{\hsabs{X_i-\vartheta}>t}
 =\Prob\hsparen{\hsset{\omega\in\Omega\colon\hsabs{V_i\hsparen{\omega}-\vartheta}>t}\backslash E_i}
   +\mathbf1_{\hsparen{t,\infty}}\hsparen{\hsabs{\vartheta}}\Prob\hsparen{E_i}\le\frac{v^p}{t^p}+\alpha\mathbf1_{\hsparen{0,A}}\hsparen{t}\dott
 \end{aligned}
\end{equation}}
\argument{
 \lref{block-tail};
 the assumption that $\hsparen{V_i,\mathbf1_{E_i}}$, $i\in\hsset{1,2,\ldots,h}$, are independent;
 the fact that for all $i\in\hsset{1,2,\ldots,h}$ it holds that $X_i=V_i\mathbf1_{\Omega\backslash E_i}$;
 the fact that $M=\varphi\hsparen{\operatorname{median}\hsparen{X_1,X_2,\ldots,X_h}}$;
 the fact that for all $z\in\R$ it holds that $\hsabs{\varphi\hsparen{z}-\vartheta}\le\hsabs{z-\vartheta}$;
 the fact that for all $t\in\hsparen{0,\infty}$, $z=\hsparen{z_1,\ldots,z_h}\in\R^h$
 with $\hsabs{\operatorname{median}\hsparen{z}-\vartheta}>t$ it holds that
 $2\hsparen{\#\hsset{i\in\hsset{1,2,\ldots,h}\colon\hsabs{z_i-\vartheta}>t}}\ge h+1$;
 the fact that $\binom{h}{\hsparen{h+1}/2}\le2^h$;
}{that for all $t\in\hsparen{0,\infty}$ it holds that
\begin{equation}\llabel{median-tail}
 \Prob\hsparen{\hsabs{M-\vartheta}>t}
 \le\sum_{J\subseteq\hsset{1,2,\ldots,h},\,2\hsparen{\#J}=h+1}\prod_{i\in J}\Prob\hsparen{\hsabs{X_i-\vartheta}>t}
 \le2^h\hsparen[\bigg]{\frac{v^p}{t^p}+\alpha\mathbf1_{\hsparen{0,A}}\hsparen{t}}^{(h+1)/2}\dott
\end{equation}}
\argument{
 \lref{median-tail};
 the assumption that $\delta\in\hsopenclosed{0,A}$;
 the fact that for all $B\in\mathcal B\hsparen{\R}$ it holds that $M^{-1}\hsparen{B}\in\mathcal F$;
}{that
\begin{equation}\llabel{eq:cost:median-tail-integral}
 \begin{aligned}
 \E\hsbrackets{\hsabs{M-\vartheta}^2}
 &=2\int_0^\infty t\Prob\hsparen{\hsabs{M-\vartheta}>t}\dd t\\
 &\le\delta^2+2^h\hsparen{A^2-\delta^2}\hsparen[\bigg]{\frac{v^p}{\delta^p}+\alpha}^{(h+1)/2}
 +2^{h+1}v^{p(h+1)/2}\int_A^\infty t^{1-p(h+1)/2}\dd t\dott
 \end{aligned}
\end{equation}}
\argument{
 \lref{eq:cost:median-tail-integral};
 the assumption that $p>1$;
 the assumption that $h\ge3$;
 the fact that for all $s\in\hsparen{2,\infty}$ it holds that
 $\int_A^\infty t^{1-s}\dd t=\hsbrackets{s-2}^{-1}A^{2-s}$;
}{\lref{eq:cost:median-projection}\dott}
\end{aproof}

\begin{athm}{lemma}{lem:cost:cap}
Assume \cref{set:cost:work}, let $\hsparen{\Omega,\mathcal F,\Prob}$ be a probability space,
let $d\in\N$, $p\in\hsopenclosed{1,2}$, $M,L\in\hsclosedopen{1,\infty}$, $\delta\in\hsopenclosed{0,1}$,
$\varphi\in\hsset{\mathrm{id}_{\R},\clip_{-M,M}}$, let $q=p\hsparen{p-1}^{-1}$, let $n_1,n_2,n_3\in\N$ satisfy
$n_1=\hsceil{\hsparen{32M\delta^{-1}}^q}$, $n_2=\hsceil{16n_1L}$, and
\begin{equation}\llabel{eq:cost:budgets}
 n_3=\min\hsset{k\in\hsset{1,3,5,\ldots}\colon 2^k\delta^4\ge16M^4},
\end{equation}
let $N,Q\in\N$, $h\in\hsset{1,3,5,\ldots}$ satisfy $N\ge n_1$, $Q\ge16NL$, and $h\ge n_3$,
let $I=\hsset{1,2,\ldots,h}\times\hsset{1,2,\ldots,N}$,
let $Z\colon\R^d\times\Omega\to\R$ and $\mathcal K\colon\Omega\to\hsbrackets{0,\infty}$ be measurable,
assume $\E\hsbrackets{\mathcal K}\le L$, assume for all $x\in\R^d$ that
$\LpNorm{Z\hsparen{x}}_{L^p\hsparen{\Prob;\R}}\le M$,
for every $\hsparen{i,j}\in I$ let $Y_{i,j}\colon\R^d\times\Omega\to\R$ and
$\xi_{i,j}\colon\Omega\to\hsbrackets{0,\infty}$ be measurable,
assume for all $x\in\R^d$ that
$\hsparen{Y_{1,1}\hsparen{x},\xi_{1,1}}_*\hsparen{\Prob}=\hsparen{Z\hsparen{x},\mathcal K}_*\hsparen{\Prob}$ and that
$\hsparen{Y_{i,j}\hsparen{x},\xi_{i,j}}$, $\hsparen{i,j}\in I$, are \iid,
for every $\hsparen{i,j}\in I$ let $R_{i,j}\in\mathsf{Procedure}$ satisfy
$\mathsf{Input}_{R_{i,j}}=\R^d$, $\mathsf{Seed}_{R_{i,j}}=\Omega$, and
$\mathsf{OutDim}_{R_{i,j}}=1$,
let $J_{i,j}\subseteq\hsset{1,2,\ldots,\mathsf{Lines}_{R_{i,j}}}$,
and let $\ell_{i,j}\in\hsset{1,2,\ldots,\mathsf{Reg}_{R_{i,j}}}$,
assume for all $\hsparen{i,j}\in I$ that $\mathsf{Data}_{R_{i,j}}=\mathsf{Data}_{R_{1,1}}$,
for every $\hsparen{i,j}\in I$, $k\in\N_0$ let $\lambda_{i,j,k}\colon\R^d\times\Omega\to\hsclosedopen{0,\infty}$
satisfy for all $x\in\R^d$, $\omega\in\Omega$ that
\begin{equation}\llabel{step-allowance}
 \lambda_{i,j,k}\hsparen{x,\omega}
 =\mathbf1_{J_{i,j}}\hsparen[\big]{\coord{\mathsf{path}_{R_{i,j}}\hsparen{x,\omega,k}}{1}}
 \max\hsset[\big]{1,\coord{\coord{\mathsf{path}_{R_{i,j}}\hsparen{x,\omega,k}}{2}}{\ell_{i,j}}},
\end{equation}
assume for all $\hsparen{i,j}\in I$, $x\in\R^d$ that
$\xi_{i,j}=\sum_{k=0}^\infty\lambda_{i,j,k}\hsparen{x}$,
assume for all $\hsparen{i,j}\in I$, $x\in\R^d$, $\omega\in\Omega$, $m\in\N$ that
\begin{equation}\llabel{prefix-work}
 \sum_{k=0}^{m-1}\mathsf{fee}_{R_{i,j}}\hsparen{x,\omega,k}
 \le\sum_{k=0}^{m-1}\lambda_{i,j,k}\hsparen{x,\omega},
\end{equation}
assume for all $\hsparen{i,j}\in I$, $x\in\R^d$, $\omega\in\Omega$ with $\xi_{i,j}\hsparen{\omega}<\infty$ that
$\mathsf{Result}_{R_{i,j}}\hsparen{x,\omega}=\hsparen{Y_{i,j}\hsparen{x,\omega}}$,
for every $i\in\hsset{1,2,\ldots,h}$ let
$A_i=\hsset{\omega\in\Omega\colon\sum_{j=1}^N\xi_{i,j}\hsparen{\omega}>Q}$,
let $V_i\colon\R^d\times\Omega\to\R$ satisfy $V_i=N^{-1}\sum_{j=1}^N Y_{i,j}$, and
let $X_i\colon\R^d\times\Omega\to\R$ satisfy for all $x\in\R^d$ that
$X_i\hsparen{x}=V_i\hsparen{x}\mathbf1_{\Omega\backslash A_i}$,
and let $\Phi\colon\R^d\times\Omega\to\R$ satisfy for all $x\in\R^d$ that
$\Phi\hsparen{x}
=\varphi\hsparen{\operatorname{median}\hsparen{X_1\hsparen{x},X_2\hsparen{x},\ldots,X_h\hsparen{x}}}$ \cfload.
Then there exists $\mathbf{q}\in\mathsf{Procedure}$ with $\mathsf{Input}_{\mathbf{q}}=\R^d$,
$\mathsf{Seed}_{\mathbf{q}}=\Omega$, and $\mathsf{Data}_{\mathbf{q}}=\mathsf{Data}_{R_{1,1}}$ such that
\begin{enumerate}[label=(\roman*)]
\item\llabel{error} it holds that
$\sup_{x\in\R^d}\LpNorm{\Phi\hsparen{x}-\E\hsbrackets{Z\hsparen{x}}}_{L^2\hsparen{\Prob;\R}}
\le\sqrt2\,\delta$,
\item\llabel{procedure} it holds for all $x\in\R^d$, $\omega\in\Omega$ that
$\mathsf{Result}_{\mathbf{q}}\hsparen{x,\omega}=\hsparen{\Phi\hsparen{x,\omega}}$ and
$\work\hsparen{\hsparen{-1,\hsparen{\mathbf{q},x,\omega}}}\le8h\hsparen{Q+N+h}$,
and
\item\llabel{work} it holds for all $x\in\R^d$, $\omega\in\Omega$ with
$\hsparen{N,Q,h}=\hsparen{n_1,n_2,n_3}$ that
\begin{equation}\llabel{eq:cost:postprocess-work}
 \work\hsparen{\hsparen{-1,\hsparen{\mathbf{q},x,\omega}}}
 \le \hsparen{10^6}^{q+4}L\hsparen[\bigg]{\frac{M}{\delta}}^q\hsbrackets[\bigg]{1+\ln\hsparen[\bigg]{\frac{M}{\delta}}}.
\end{equation}
\end{enumerate}
\cfout
\end{athm}
\begin{aproof}
\argument{
 \lref{eq:cost:budgets};
 the assumption that $N\ge n_1$;
 the assumption that $Q\ge16NL$;
 the assumption that for all $x\in\R^d$ it holds that $\LpNorm{Z\hsparen{x}}_{L^p\hsparen{\Prob;\R}}\le M$;
 the assumption that $\E\hsbrackets{\mathcal K}\le L$;
 the fact that for all $i\in\hsset{1,2,\ldots,h}$ it holds that $A_i\in\mathcal F$;
 the fact that for all $\hsparen{i,j}\in I$ it holds that $\hsparen{\xi_{i,j}}_*\hsparen{\Prob}=\mathcal K_*\hsparen{\Prob}$;
 Markov's inequality;
 the fact that for all $i\in\hsset{1,2,\ldots,h}$, $x\in\R^d$ it holds that $Y_{i,j}\hsparen{x}$,
 $j\in\hsset{1,2,\ldots,N}$, are \iid\ and that $\hsparen{Y_{i,1}\hsparen{x}}_*\hsparen{\Prob}=\hsparen{Z\hsparen{x}}_*\hsparen{\Prob}$;
 \cref{lem:sample:mean} (applied for every $i\in\hsset{1,2,\ldots,h}$, $x\in\R^d$ with
 $\hsparen{\Omega,\mathcal S,\Prob}\curvearrowleft\hsparen{\Omega,\mathcal F,\Prob}$,
 $p\curvearrowleft p$, $m\curvearrowleft N$, $\mathcal E\curvearrowleft\R$,
 $\hsinner{\cdot,\cdot}_{\mathcal E}\curvearrowleft\hsparen{\R^2\ni\hsparen{u,v}\mapsto uv\in\R}$,
 $\hsnorm{\cdot}_{\mathcal E}\curvearrowleft\hsabs{\cdot}$,
 $\hsparen{\mathcal Z_j}_{j=1}^m\curvearrowleft\hsparen{Y_{i,j}\hsparen{x}}_{j=1}^N$
 in the notation of \cref{lem:sample:mean});
}{that for all $i\in\hsset{1,2,\ldots,h}$, $x\in\R^d$ it holds that
$\hsabs{\E\hsbrackets{Z\hsparen{x}}}\le M$, $\Prob\hsparen{A_i}\le NL/Q\le1/16$, and
\begin{equation}\llabel{block-moment}
 \LpNorm{V_i\hsparen{x}-\E\hsbrackets{Z\hsparen{x}}}_{L^p\hsparen{\Prob;\R}}\le2MN^{-1/q}\le\frac{\delta}{16}\dott
\end{equation}}
\argument{
 the assumption that for all $x\in\R^d$ it holds that $\hsparen{Y_{i,j}\hsparen{x},\xi_{i,j}}$, $\hsparen{i,j}\in I$, are \iid[];
 the fact that for all $i\in\hsset{1,2,\ldots,h}$, $x\in\R^d$ it holds that
 $\sigma\hsparen{V_i\hsparen{x},\mathbf1_{A_i}}\subseteq
 \sigma\hsparen{Y_{i,j}\hsparen{x},\xi_{i,j}\colon j\in\hsset{1,2,\ldots,N}}$;
}{that for all $x\in\R^d$ it holds that
\begin{equation}\llabel{block-law}
 \hsparen{\hsparen{V_i\hsparen{x},\mathbf1_{A_i}}_{i=1}^h}_*\hsparen{\Prob}
 =\bigotimes_{i=1}^h\hsparen{V_i\hsparen{x},\mathbf1_{A_i}}_*\hsparen{\Prob}\dott
\end{equation}}
\argument{
 \lref{eq:cost:budgets}; \lref{block-moment}; \lref{block-law};
 the assumption that $h\ge n_3$;
 the fact that $n_3\ge5$;
 \cref{lem:cost:median-projection} (applied for every $x\in\R^d$ with
 $\hsparen{\Omega,\mathcal F,\Prob}\curvearrowleft\hsparen{\Omega,\mathcal F,\Prob}$, $A\curvearrowleft M$, $p\curvearrowleft p$,
 $h\curvearrowleft h$, $\vartheta\curvearrowleft\E\hsbrackets{Z\hsparen{x}}$, $v\curvearrowleft\delta/16$,
 $\alpha\curvearrowleft1/16$, $\delta\curvearrowleft\delta$, $\varphi\curvearrowleft\varphi$,
 $\hsparen{V_i}_{i=1}^h\curvearrowleft\hsparen{V_i\hsparen{x}}_{i=1}^h$,
 $\hsparen{E_i}_{i=1}^h\curvearrowleft\hsparen{A_i}_{i=1}^h$,
 $\hsparen{X_i}_{i=1}^h\curvearrowleft\hsparen{X_i\hsparen{x}}_{i=1}^h$,
 $M\curvearrowleft\Phi\hsparen{x}$ in the notation of \cref{lem:cost:median-projection});
 the fact that $p\hsparen{h+1}/2-2>1$;
 the fact that $16^{-p}+1/16\le1/8$;
 the fact that $2^{h+1}16^{-p\hsparen{h+1}/2}\le2^{-h/2}$;
}{that for all $x\in\R^d$ it holds that
\begin{equation}\llabel{median-error}
 \LpNorm{\Phi\hsparen{x}-\E\hsbrackets{Z\hsparen{x}}}_{L^2\hsparen{\Prob;\R}}^2
 \le\delta^2+2^{1-h/2}M^2\le2\delta^2\dott
\end{equation}}
\argument{\lref{median-error};}{\cref{lem:cost:cap.error}\dott}
In the following let $\mathbb I=\bigcup_{m=1}^\infty\bigcup_{v=1}^\infty\coord{\mathsf{Model}_{R_{1,1},m,v}}{1}$,
for every $a,\iota,j,k,l\in\N$ let $G_{a,\iota,j,k,l}\in\mathbb I^5$ satisfy
\begin{equation}\llabel{guard}
 G_{a,\iota,j,k,l}
 =\hsparen[\Bigg]{\begin{aligned}
 &\hsparen{6,\iota,a+1,j+1,j+2},\hsparen{1,a+2,a+1,j+3},
 \hsparen{1,a+2,\iota,j+3},\\
 &\hsparen{6,a+2,a,j+4,l},\hsparen{3,a,a,a+2,k}
 \end{aligned}},
\end{equation}
and for every $\beta\in I$ let $\rho_\beta\colon\hsset{0,1,\ldots,\mathsf{Lines}_{R_\beta}}\to\N$
satisfy for all $s\in\hsset{1,2,\ldots,\mathsf{Lines}_{R_\beta}}$ that
\begin{equation}\llabel{instruction-addresses}
 \rho_\beta\hsparen{0}=4+\mathsf{Lines}_{R_\beta}+5\hsparen{\#J_\beta}
 \qquad\text{and}\qquad
 \rho_\beta\hsparen{s}=3+s+5\hsparen{\#\hsset{u\in J_\beta\colon u<s}},
\end{equation}
for every $s\in\hsset{1,2,\ldots,\mathsf{Lines}_{R_\beta}}$ let $w_{\beta,s}\in\mathbb I$ satisfy for all $m,a\in\N$,
$u=\hsparen{u_1,\ldots,u_m}\in\coord{\mathsf{Machine}_{R_\beta}}{1}$
with $u=\mathsf{op}_{R_\beta,s}$ and $a=m-1-\mathbf1_{\hsset{6}}\hsparen{u_1}$ that
$w_{\beta,s}=\hsparen{u_1,u_2,\ldots,u_a}\mathbin{\tupleconcat}\mathop{\tupleconcat}\nolimits_{v=a+1}^m\hsparen{\rho_\beta\hsparen{u_v}}$
and let $B_{\beta,s}\in\mathbb I^{1+5\mathbf1_{J_\beta}\hsparen{s}}$ satisfy for all $j\in\N$ with $j=\rho_\beta\hsparen{s}$ that
\begin{equation}\llabel{guarded-code}
 B_{\beta,s}=
 \begin{cases}
 G_{\mathsf{Reg}_{R_\beta}+2,\ell_\beta,j,j+5,\rho_\beta\hsparen{0}+1}
 \mathbin{\tupleconcat}\hsparen{w_{\beta,s}}&\colon s\in J_\beta\\
 \hsparen{w_{\beta,s}}&\colon s\notin J_\beta,
 \end{cases}
\end{equation}
and let $P_\beta\in\mathbb I^{7+\mathsf{Lines}_{R_\beta}+5\#J_\beta}$ satisfy for all $a,l,u\in\N$
with $a=\mathsf{Reg}_{R_\beta}+2$, $l=\rho_\beta\hsparen{0}+1$,
and $u=\coord{\mathsf{Return}_{R_\beta}}{1}$ that
\begin{equation}\llabel{capped-code}
 \begin{aligned}
 P_\beta={}&\hsparen{\hsparen{1,a,d+1,2},\hsparen{0,a+1,1,3},\hsparen{0,d+1,0,4}}
 \mathbin{\tupleconcat}\mathop{\tupleconcat}\nolimits_{s=1}^{\mathsf{Lines}_{R_\beta}} B_{\beta,s}\\
 &{}\mathbin{\tupleconcat}\hsparen{\hsparen{1,a+2,u,0},\hsparen{0,a+1,0,l+1},\hsparen{0,a+2,0,l+2},\hsparen{0,a,0,0}}\ifnocf.
 \end{aligned}
\end{equation}
\cfload[.]
\startnewargseq
\argument{
 \lref{step-allowance}; \lref{prefix-work};
}{that for all $\hsparen{i,j}\in I$, $x\in\R^d$, $\omega\in\Omega$, $k\in\N_0$ it holds that
\begin{equation}\llabel{guarded-prefix-work}
 3\#\hsset{\nu\in\N_0\cap\hsclosedopen{0,k}\colon\lambda_{i,j,\nu}\hsparen{x,\omega}>0}
 +\sum_{\nu=0}^{k-1}\mathsf{fee}_{R_{i,j}}\hsparen{x,\omega,\nu}
 \le4\sum_{\nu=0}^{k-1}\lambda_{i,j,\nu}\hsparen{x,\omega}\dott
\end{equation}}
\argument{
 \lref{step-allowance};
 the assumption that for all $\hsparen{i,j}\in I$, $x\in\R^d$ it holds that
 $\xi_{i,j}=\sum_{\nu=0}^\infty\lambda_{i,j,\nu}\hsparen{x}$;
}{that for all $\hsparen{i,j}\in I$, $x\in\R^d$, $\omega\in\Omega$, $s\in\hsbrackets{0,Q}$ with
$\xi_{i,j}\hsparen{\omega}>s$ there exists $k\in\N_0$ such that
\begin{equation}\llabel{rejected-step}
 \sum_{\nu=0}^{k-1}\lambda_{i,j,\nu}\hsparen{x,\omega}
 \le s<\sum_{\nu=0}^{k}\lambda_{i,j,\nu}\hsparen{x,\omega}\dott
\end{equation}}
\argument{
 \cref{def:cost:register.register-instructions}; \cref{def:cost:register.register-transition};
 \cref{set:cost:work.input-loading}; \cref{set:cost:work.register-transition};
 \cref{set:cost:work.step-recursion}; \cref{set:cost:work.finite-execution};
 \cref{set:cost:work.infinite-execution}; \cref{set:cost:work.admissible-program}; \cref{set:cost:work.program-availability};
 \cref{set:cost:work.work-trace}; \cref{set:cost:work.evaluation-work};
 \lref{step-allowance}; \lref{prefix-work}; \lref{guard}; \lref{instruction-addresses}; \lref{guarded-code}; \lref{capped-code};
 \lref{guarded-prefix-work}; \lref{rejected-step};
 the assumption that for all $\hsparen{i,j}\in I$ it holds that
 $\mathsf{Input}_{R_{i,j}}=\R^d$, $\mathsf{Seed}_{R_{i,j}}=\Omega$, and $\mathsf{OutDim}_{R_{i,j}}=1$;
 the assumption that for all $\hsparen{i,j}\in I$, $x\in\R^d$ it holds that
 $\xi_{i,j}=\sum_{\nu=0}^\infty\lambda_{i,j,\nu}\hsparen{x}$;
 the assumption that for all $\hsparen{i,j}\in I$, $x\in\R^d$, $\omega\in\Omega$ with $\xi_{i,j}\hsparen{\omega}<\infty$
 it holds that $\mathsf{Result}_{R_{i,j}}\hsparen{x,\omega}=\hsparen{Y_{i,j}\hsparen{x,\omega}}$;
}{that for all $\hsparen{i,j}\in I$ there exists $\mathfrak u_{i,j}\in\mathsf{Procedure}$ with $\mathsf{Seed}_{\mathfrak u_{i,j}}=\Omega$ and
$\mathsf{Data}_{\mathfrak u_{i,j}}=\mathsf{Data}_{R_{i,j}}$ which satisfies that
$\mathsf{Input}_{\mathfrak u_{i,j}}=\hsset{x\mathbin{\tupleconcat}\hsparen{s}\colon x\in\R^d,\,s\in\hsbrackets{0,Q}}$,
that $\mathsf{Code}_{\mathfrak u_{i,j}}=P_{i,j}$,
that $\mathsf{Return}_{\mathfrak u_{i,j}}=\hsparen{\mathsf{Reg}_{R_{i,j}}+3,\mathsf{Reg}_{R_{i,j}}+4,\mathsf{Reg}_{R_{i,j}}+2}$,
and that for all $x\in\R^d$, $\omega\in\Omega$, $s\in\hsbrackets{0,Q}$, $a\in\hsbrackets{0,\infty}$,
$t\in\hsset{0,1}$ with $a=\xi_{i,j}\hsparen{\omega}$ and $t=\mathbf1_{\hsbrackets{0,s}}\hsparen{a}$ it holds that
$\mathsf{Result}_{\mathfrak u_{i,j}}\hsparen{x\mathbin{\tupleconcat}\hsparen{s},\omega}
=\hsparen{t,tY_{i,j}\hsparen{x,\omega},s-\min\hsset{s,a}}$ and
\begin{equation}\llabel{capped-call}
 \work\hsparen{\hsparen{-1,\hsparen{\mathfrak u_{i,j},x\mathbin{\tupleconcat}\hsparen{s},\omega}}}
 \le4\min\hsset{s,a}+2\dott
\end{equation}}
In the following for every $a,t,u,z,j,k\in\N$ let $F_{a,t,u,z,j,k}\in\mathbb I^3$ satisfy
\begin{equation}\llabel{accumulator-code}
 F_{a,t,u,z,j,k}
 =\hsparen{\hsparen{6,t,z,j+2,j+1},\hsparen{2,a,a,u,k},\hsparen{0,a,0,0}}\ifnocf.
\end{equation}
\cfload[.]
\startnewargseq
\argument{
 \cref{def:cost:register.register-instructions}; \cref{def:cost:register.register-transition};
 \cref{set:cost:work.input-loading}; \cref{set:cost:work.register-transition};
 \cref{set:cost:work.finite-execution}; \cref{set:cost:work.admissible-program};
 \cref{set:cost:work.program-availability}; \cref{set:cost:work.work-sequence};
 \cref{set:cost:work.evaluation-work}; \lref{capped-call}; \lref{accumulator-code};
 the assumption that for all $\hsparen{i,j}\in I$ it holds that $\mathsf{Data}_{R_{i,j}}=\mathsf{Data}_{R_{1,1}}$;
 the fact that for all $i\in\hsset{1,2,\ldots,h}$, $x\in\R^d$ it holds that
 $X_i\hsparen{x}=N^{-1}\mathbf1_{\Omega\backslash A_i}\sum_{j=1}^N Y_{i,j}\hsparen{x}$;
 the fact that for all $i\in\hsset{1,2,\ldots,h}$, $\omega\in\Omega$,
 $s=\hsparen{s_0,\ldots,s_N}\in\hsbrackets{0,Q}^{N+1}$ with $s_0=Q$ and
 $\forall\,j\in\hsset{1,2,\ldots,N}\colon s_j=s_{j-1}-\min\hsset{s_{j-1},\xi_{i,j}\hsparen{\omega}}$
 it holds that $\sum_{j=1}^N\min\hsset{s_{j-1},\xi_{i,j}\hsparen{\omega}}=Q-s_N\le Q$ and that
 $\mathbf1_{\Omega\backslash A_i}\hsparen{\omega}
 =\prod_{j=1}^N\mathbf1_{\hsbrackets{0,s_{j-1}}}\hsparen{\xi_{i,j}\hsparen{\omega}}$;
}{that for all $i\in\hsset{1,2,\ldots,h}$ there exists $\mathfrak v_i\in\mathsf{Procedure}$ with
$\mathsf{Input}_{\mathfrak v_i}=\R^d$, $\mathsf{Seed}_{\mathfrak v_i}=\Omega$, and
$\mathsf{Data}_{\mathfrak v_i}=\mathsf{Data}_{R_{1,1}}$ which satisfies that
for all $x\in\R^d$, $\omega\in\Omega$ it holds that
$\mathsf{Result}_{\mathfrak v_i}\hsparen{x,\omega}=\hsparen{X_i\hsparen{x,\omega}}$ and
\begin{equation}\llabel{block-work}
 \work\hsparen{\hsparen{-1,\hsparen{\mathfrak v_i,x,\omega}}}\le4Q+4N+1\dott
\end{equation}}
In the following for every $i\in\N\cap\hsbrackets{2,h}$, $j\in\N\cap\hsclosedopen{1,i}$ let
$\mathcal H_{i,j}\in\mathbb I^4$ satisfy for all $v\in\N$
with $v=2\hsparen{i-1}\hsparen{i-2}+4\hsparen{i-j}-3$ that
\begin{equation}\llabel{sorting-instructions}
 \mathcal H_{i,j}
 =\hsparen{\hsparen{6,j,j+1,v+4,v+1},\hsparen{1,h+1,j,v+2},
 \hsparen{1,j,j+1,v+3},\hsparen{1,j+1,h+1,v+4}},
\end{equation}
let $\mathcal T\in\mathbb I^{2h\hsparen{h-1}}$ satisfy
\begin{equation}\llabel{sorting-code}
 \mathcal T=\mathop{\tupleconcat}\nolimits_{i=2}^h
 \hsparen[\bigg]{\mathop{\tupleconcat}\nolimits_{j=1}^{i-1}\mathcal H_{i,i-j}},
\end{equation}
and for every $j\in\N\cap\hsclosedopen{1,h}$ let $\mathbf S_j\colon\R^h\to\R^h$
satisfy for all $x=\hsparen{x_1,\ldots,x_h}\in\R^h$, $k\in\hsset{1,2,\ldots,h}$ that
\begin{equation}\llabel{comparison-output}
 \coord{\mathbf S_j\hsparen{x}}{k}
 =\begin{cases}
 \min\hsset{x_j,x_{j+1}}&\colon k=j\\
 \max\hsset{x_j,x_{j+1}}&\colon k=j+1\\
 x_k&\colon k\notin\hsset{j,j+1}\ifnocf.
 \end{cases}
\end{equation}
\cfload[.]
\startnewargseq
\argument{
 \cref{def:cost:register.register-instructions}; \cref{def:cost:register.register-transition};
 \cref{set:cost:work.admissible-program}; \cref{set:cost:work.program-availability};
 \cref{set:cost:work.work-sequence}; \cref{set:cost:work.evaluation-work};
 \lref{sorting-instructions}; \lref{sorting-code}; \lref{comparison-output};
 the fact that for all $i\in\N\cap\hsbrackets{2,h}$, $x=\hsparen{x_1,\ldots,x_h}\in\R^h$,
 $y=\hsparen{y_1,\ldots,y_h}\in\R^h$
 with $\hsparen{\forall\,k\in\N\cap\hsclosedopen{1,i-1}\colon x_k\le x_{k+1}}$ and
 $y=\hsparen{\mathbf S_1\circ\cdots\circ\mathbf S_{i-1}}\hsparen{x}$
 it holds that $\forall\,k\in\N\cap\hsclosedopen{1,i}\colon y_k\le y_{k+1}$;
 the assumption that $\varphi\in\hsset{\mathrm{id}_{\R},\clip_{-M,M}}$;
 the fact that for all $y\in\R$ it holds that
 $\clip_{-M,M}\hsparen{y}=\max\hsset{-M,\min\hsset{M,y}}$;
}{that there exists $\mathbf{p}\in\mathsf{Procedure}$ with $\mathsf{Input}_{\mathbf{p}}=\R^h$,
$\mathsf{Seed}_{\mathbf{p}}=\Omega$, and $\mathsf{Data}_{\mathbf{p}}=\mathsf{Data}_{R_{1,1}}$ which satisfies that
for all $y\in\R^h$, $\omega\in\Omega$ it holds that
$\mathsf{Result}_{\mathbf{p}}\hsparen{y,\omega}=\hsparen{\varphi\hsparen{\operatorname{median}\hsparen{y}}}$ and
\begin{equation}\llabel{sorting-work}
 \work\hsparen{\hsparen{-1,\hsparen{\mathbf{p},y,\omega}}}\le\frac{h\hsparen{h-1}}{2}+2\dott
\end{equation}}
\startnewargseq
\argument{
 \cref{def:cost:register.register-instructions}; \cref{def:cost:register.register-transition};
 \cref{set:cost:work.admissible-program}; \cref{set:cost:work.program-availability};
 \cref{set:cost:work.work-sequence}; \cref{set:cost:work.evaluation-work}; \lref{block-work}; \lref{sorting-work};
 the fact that for all $x\in\R^d$ it holds that
 $\Phi\hsparen{x}
 =\varphi\hsparen{\operatorname{median}\hsparen{X_1\hsparen{x},X_2\hsparen{x},\ldots,X_h\hsparen{x}}}$;
}{that there exists $\mathbf{q}\in\mathsf{Procedure}$ with $\mathsf{Input}_{\mathbf{q}}=\R^d$,
$\mathsf{Seed}_{\mathbf{q}}=\Omega$, and $\mathsf{Data}_{\mathbf{q}}=\mathsf{Data}_{R_{1,1}}$
which satisfies that for all $x\in\R^d$, $\omega\in\Omega$ it holds that
$\mathsf{Result}_{\mathbf{q}}\hsparen{x,\omega}=\hsparen{\Phi\hsparen{x,\omega}}$ and
\begin{equation}\llabel{counted-work}
 \work\hsparen{\hsparen{-1,\hsparen{\mathbf{q},x,\omega}}}
 \le h\hsparen{4Q+4N+1}+\frac{h\hsparen{h-1}}{2}+2\le8h\hsparen{Q+N+h}\dott
\end{equation}}
\startnewargseq
\argument{
 \lref{eq:cost:budgets};
 the assumption that $L\ge1$;
 the fact that $M/\delta\ge1$;
 the fact that $q\ge2$;
 the fact that for all $z\in\hsclosedopen{1,\infty}$ it holds that $\ln z\le z-1$;
}{that $n_3\le n_1$, $n_2+n_1+n_3\le19n_1L$, and
\begin{equation}\llabel{allocation-bounds}
 n_3n_1\le14\hsparen[\bigg]{\frac{32M}{\delta}}^q\hsbrackets[\bigg]{1+\ln\hsparen[\bigg]{\frac{M}{\delta}}}\dott
\end{equation}}
\argument{
 \lref{counted-work}; \lref{allocation-bounds};
}{\cref{lem:cost:cap.procedure,lem:cost:cap.work}\dott}
\end{aproof}

\begin{athm}{corollary}{cor:cost:cap-enlargement}
Assume \cref{set:cost:work}, let $\hsparen{\Omega,\mathcal F,\Prob}$ be a probability space,
let $d\in\N$, $p\in\hsopenclosed{1,2}$, $M,L,\Lambda\in\hsclosedopen{1,\infty}$,
$\delta\in\hsopenclosed{0,1}$, $\varphi\in\hsset{\mathrm{id}_{\R},\clip_{-M,M}}$,
let $n_1,n_2\in\N$ satisfy $n_1=\hsceil{\hsparen{32M\delta^{-1}}^{p/(p-1)}}$ and
$n_2=\min\hsset{k\in\hsset{1,3,5,\ldots}\colon 2^k\delta^4\ge16M^4}$,
let $N,Q\in\N$, $h\in\hsset{1,3,5,\ldots}$ satisfy
\begin{equation}\llabel{budgets}
 n_1\le N\le\Lambda n_1,\qquad 16NL\le Q\le\Lambda\hsceil{16NL},
 \qquad\text{and}\qquad n_2\le h\le\Lambda n_2,
\end{equation}
let $I=\hsset{1,2,\ldots,h}\times\hsset{1,2,\ldots,N}$,
for every $\hsparen{i,j}\in I$ let $Y_{i,j}\colon\R^d\times\Omega\to\R$ and
$\xi_{i,j}\colon\Omega\to\hsbrackets{0,\infty}$ be measurable,
assume $\E\hsbrackets{\xi_{1,1}}\le L$,
assume for all $x\in\R^d$ that $\LpNorm{Y_{1,1}\hsparen{x}}_{L^p\hsparen{\Prob;\R}}\le M$ and that
$\hsparen{Y_{i,j}\hsparen{x},\xi_{i,j}}$, $\hsparen{i,j}\in I$, are \iid,
for every $\hsparen{i,j}\in I$ let $R_{i,j}\in\mathsf{Procedure}$ satisfy
$\mathsf{Input}_{R_{i,j}}=\R^d$, $\mathsf{Seed}_{R_{i,j}}=\Omega$, and
$\mathsf{OutDim}_{R_{i,j}}=1$,
let $J_{i,j}\subseteq\hsset{1,2,\ldots,\mathsf{Lines}_{R_{i,j}}}$,
and let $\ell_{i,j}\in\hsset{1,2,\ldots,\mathsf{Reg}_{R_{i,j}}}$,
assume for all $\hsparen{i,j}\in I$ that $\mathsf{Data}_{R_{i,j}}=\mathsf{Data}_{R_{1,1}}$,
for every $\hsparen{i,j}\in I$, $k\in\N_0$ let $\lambda_{i,j,k}\colon\R^d\times\Omega\to\hsclosedopen{0,\infty}$
satisfy for all $x\in\R^d$, $\omega\in\Omega$ that
\begin{equation}\llabel{step-allowance}
 \lambda_{i,j,k}\hsparen{x,\omega}
 =\mathbf1_{J_{i,j}}\hsparen[\big]{\coord{\mathsf{path}_{R_{i,j}}\hsparen{x,\omega,k}}{1}}
 \max\hsset[\big]{1,\coord{\coord{\mathsf{path}_{R_{i,j}}\hsparen{x,\omega,k}}{2}}{\ell_{i,j}}},
\end{equation}
assume for all $\hsparen{i,j}\in I$, $x\in\R^d$ that
$\xi_{i,j}=\sum_{k=0}^\infty\lambda_{i,j,k}\hsparen{x}$,
assume for all $\hsparen{i,j}\in I$, $x\in\R^d$, $\omega\in\Omega$, $m\in\N$ that
\begin{equation}\llabel{prefix-work}
 \sum_{k=0}^{m-1}\mathsf{fee}_{R_{i,j}}\hsparen{x,\omega,k}
 \le\sum_{k=0}^{m-1}\lambda_{i,j,k}\hsparen{x,\omega},
\end{equation}
assume for all $\hsparen{i,j}\in I$, $x\in\R^d$, $\omega\in\Omega$ with $\xi_{i,j}\hsparen{\omega}<\infty$ that
$\mathsf{Result}_{R_{i,j}}\hsparen{x,\omega}=\hsparen{Y_{i,j}\hsparen{x,\omega}}$,
for every $i\in\hsset{1,2,\ldots,h}$ let
$A_i=\hsset{\omega\in\Omega\colon\sum_{j=1}^N\xi_{i,j}\hsparen{\omega}>Q}$,
let $V_i\colon\R^d\times\Omega\to\R$ satisfy $V_i=N^{-1}\sum_{j=1}^N Y_{i,j}$, and
let $X_i\colon\R^d\times\Omega\to\R$ satisfy for all $x\in\R^d$ that
$X_i\hsparen{x}=V_i\hsparen{x}\mathbf1_{\Omega\backslash A_i}$,
and let $\Phi\colon\R^d\times\Omega\to\R$ satisfy for all $x\in\R^d$ that
$\Phi\hsparen{x}
=\varphi\hsparen{\operatorname{median}\hsparen{X_1\hsparen{x},X_2\hsparen{x},\ldots,X_h\hsparen{x}}}$ \cfload.
Then
\begin{enumerate}[label=(\roman*)]
\item\llabel{error} it holds that
$\sup_{x\in\R^d}\LpNorm{\Phi\hsparen{x}-\E\hsbrackets{Y_{1,1}\hsparen{x}}}_{L^2\hsparen{\Prob;\R}}
\le\sqrt2\,\delta$
and
\item\llabel{work} there exists $\mathbf{q}\in\mathsf{Procedure}$ with $\mathsf{Input}_{\mathbf{q}}=\R^d$,
$\mathsf{Seed}_{\mathbf{q}}=\Omega$, and $\mathsf{Data}_{\mathbf{q}}=\mathsf{Data}_{R_{1,1}}$
such that for all $x\in\R^d$, $\omega\in\Omega$ it holds that
$\mathsf{Result}_{\mathbf{q}}\hsparen{x,\omega}=\hsparen{\Phi\hsparen{x,\omega}}$ and
\begin{equation}\llabel{work-bound}
 \work\hsparen{\hsparen{-1,\hsparen{\mathbf{q},x,\omega}}}
 \le\hsparen{10^6\Lambda}^{p/(p-1)+4}L\hsparen[\bigg]{\frac{M}{\delta}}^{p/(p-1)}
 \hsbrackets[\bigg]{1+\ln\hsparen[\bigg]{\frac{M}{\delta}}}.
\end{equation}
\end{enumerate}
\cfout
\end{athm}
\begin{aproof}
\argument{
 \lref{budgets};
 the assumption that $L,\Lambda\in\hsclosedopen{1,\infty}$;
 the fact that $M/\delta\ge1$;
 the fact that $p/(p-1)\ge2$;
 the fact that $n_1=\hsceil{\hsparen{32M/\delta}^{p/(p-1)}}$;
 the fact that $2^{n_2-2}<16\hsparen{M/\delta}^4\le2^{n_2}$;
 the fact that for all $u\in\hsclosedopen{1,\infty}$ it holds that $1+\ln u\le u$;
}{that $2^h\delta^4\ge16M^4$, $n_2\le7\hsparen{1+\ln\hsparen{M/\delta}}\le N$,
$N\le\Lambda n_1\le2\Lambda\hsparen{32M/\delta}^{p/(p-1)}$, and
\begin{equation}\llabel{allocation-bounds}
 Q+N+h\le17\Lambda NL+N+\Lambda N\le19\Lambda NL\dott
\end{equation}}
\argument{
 \lref{budgets}; \lref{allocation-bounds};
 the fact that $2128\hsparen{32^{p/(p-1)}}\Lambda^3\le\hsparen{10^6\Lambda}^{p/(p-1)+4}$;
}{that
\begin{equation}\llabel{enlarged-work}
 8h\hsparen{Q+N+h}\le\hsparen{10^6\Lambda}^{p/(p-1)+4}L
 \hsparen[\bigg]{\frac{M}{\delta}}^{p/(p-1)}
 \hsbrackets[\bigg]{1+\ln\hsparen[\bigg]{\frac{M}{\delta}}}\dott
\end{equation}}
\argument{
 \lref{budgets}; \lref{step-allowance}; \lref{prefix-work}; \lref{enlarged-work};
 the assumption that $\E\hsbrackets{\xi_{1,1}}\le L$;
 the assumption that for all $x\in\R^d$ it holds that $\LpNorm{Y_{1,1}\hsparen{x}}_{L^p\hsparen{\Prob;\R}}\le M$ and that
 $\hsparen{Y_{i,j}\hsparen{x},\xi_{i,j}}$, $\hsparen{i,j}\in I$, are \iid[];
 the assumption that for all $\hsparen{i,j}\in I$ it holds that
 $\mathsf{Input}_{R_{i,j}}=\R^d$, $\mathsf{Seed}_{R_{i,j}}=\Omega$,
 $\mathsf{OutDim}_{R_{i,j}}=1$, and $\mathsf{Data}_{R_{i,j}}=\mathsf{Data}_{R_{1,1}}$;
 the assumption that for all $\hsparen{i,j}\in I$, $x\in\R^d$ it holds that
 $\xi_{i,j}=\sum_{\nu=0}^\infty\lambda_{i,j,\nu}\hsparen{x}$;
 the assumption that for all $\hsparen{i,j}\in I$, $x\in\R^d$, $\omega\in\Omega$ with $\xi_{i,j}\hsparen{\omega}<\infty$
 it holds that $\mathsf{Result}_{R_{i,j}}\hsparen{x,\omega}=\hsparen{Y_{i,j}\hsparen{x,\omega}}$;
 \cref{lem:cost:cap.error,lem:cost:cap.procedure} in \cref{lem:cost:cap}
 (applied with $\hsparen{\Omega,\mathcal F,\Prob}\curvearrowleft\hsparen{\Omega,\mathcal F,\Prob}$,
 $d\curvearrowleft d$, $p\curvearrowleft p$, $M\curvearrowleft M$, $L\curvearrowleft L$,
 $\delta\curvearrowleft\delta$, $\varphi\curvearrowleft\varphi$,
 $\hsparen{n_1,n_2,n_3}\curvearrowleft\hsparen{n_1,\hsceil{16n_1L},n_2}$,
 $N\curvearrowleft N$, $Q\curvearrowleft Q$, $h\curvearrowleft h$,
 $Z\curvearrowleft Y_{1,1}$, $\mathcal K\curvearrowleft\xi_{1,1}$,
 $\hsparen{\hsparen{Y_{i,j},\xi_{i,j},R_{i,j},J_{i,j},\ell_{i,j}}}_{\hsparen{i,j}\in I}
 \curvearrowleft\hsparen{\hsparen{Y_{i,j},\xi_{i,j},R_{i,j},J_{i,j},\ell_{i,j}}}_{\hsparen{i,j}\in I}$,
 $\hsparen{\lambda_{i,j,k}}_{\hsparen{i,j}\in I,\,k\in\N_0}\curvearrowleft
 \hsparen{\lambda_{i,j,k}}_{\hsparen{i,j}\in I,\,k\in\N_0}$
 in the notation of \cref{lem:cost:cap});
}{\cref{cor:cost:cap-enlargement.error,cor:cost:cap-enlargement.work}\dott}
\end{aproof}

\subsection{Depth selection and a uniform absorption estimate}

\begin{athm}{lemma}{lem:cost:depth}
Let $c,a\in\hsparen{0,\infty}$ \cfload.
Then there exist $k\colon\hsopenclosed{0,1}\to\N$ and $n\colon\hsopenclosed{0,1}\to\N$ such that
\begin{enumerate}[label=(\roman*)]
\item\llabel{existence} it holds for all $\delta\in\hsopenclosed{0,1}$, $\varepsilon\in\hsbrackets{\delta,1}$ that
$k\hsparen{\delta}=\min\hsset{j\in\N\colon ca^{2j}\le\delta j!}$,
$n\hsparen{\delta}=2k\hsparen{\delta}$, $ca^{2k\hsparen{\delta}}\le\delta\hsparen{k\hsparen{\delta}}!$,
and $n\hsparen{\varepsilon}\le n\hsparen{\delta}$,
\item\llabel{asymptotics} it holds that
$\limsup_{\delta\to0}\max\hsset{
\hsabs{\hsabs{\ln\delta}^{-1}n\hsparen{\delta}\ln\hsabs{\ln\delta}-2},
\hsabs{\hsabs{\ln\delta}^{-1}n\hsparen{\delta}\ln\hsparen{n\hsparen{\delta}}-2}}=0$,
and
\item\llabel{sublinear} it holds that $\limsup_{\delta\to0}\hsabs{\ln\delta}^{-1}n\hsparen{\delta}=0$.
\end{enumerate}
\cfout
\end{athm}
\begin{aproof}
Throughout this proof for every $j\in\N_0$ let $s_j=\ln\hsparen{j!}-2j\ln a-\ln c$ \cfload.
\startnewargseq
\argument{
 Stirling's formula;
}{that
\begin{equation}\llabel{factorial-growth}
 \limsup_{j\to\infty}\hsabs[\bigg]{\frac{s_j}{j\ln j}-1}=0
 \qquad\text{and}\qquad
 \limsup_{j\to\infty}\hsabs[\bigg]{\frac{s_{j-1}}{j\ln j}-1}=0\dott
\end{equation}}
\argument{
 \lref{factorial-growth};
}{that for all $\delta\in\hsopenclosed{0,1}$ it holds that
\begin{equation}\llabel{nonempty-threshold}
 \hsset{j\in\N\colon s_j\ge\hsabs{\ln\delta}}\ne\varnothing\dott
\end{equation}}
\argument{
 \lref{nonempty-threshold};
}{that there exist $k\colon\hsopenclosed{0,1}\to\N$ and $n\colon\hsopenclosed{0,1}\to\N$ which satisfy that
for all $\delta\in\hsopenclosed{0,1}$ it holds that $n\hsparen{\delta}=2k\hsparen{\delta}$ and
\begin{equation}\llabel{first-index}
 k\hsparen{\delta}=\min\hsset{j\in\N\colon s_j\ge\hsabs{\ln\delta}}\dott
\end{equation}}
\startnewargseq
\argument{
 \lref{first-index};
 the fact that for all $j\in\N$ it holds that $j!e^{-s_j}=ca^{2j}$;
 the fact that for all $\delta,\varepsilon\in\hsopenclosed{0,1}$ with $\delta\le\varepsilon$ it holds that
 $\hsset{j\in\N\colon s_j\ge\hsabs{\ln\delta}}\subseteq\hsset{j\in\N\colon s_j\ge\hsabs{\ln\varepsilon}}$;
}{\cref{lem:cost:depth.existence}\dott}
\startnewargseq
\argument{
 \lref{first-index};
 the fact that for all $m\in\N$, $\delta\in\hsopenclosed{0,1}$ with
 $\hsabs{\ln\delta}>\max_{j\in\hsset{1,2,\ldots,m}}s_j$ it holds that
 $\hsset{1,2,\ldots,m}\cap\hsset{j\in\N\colon s_j\ge\hsabs{\ln\delta}}=\varnothing$;
}{that $\liminf_{\delta\to0}k\hsparen{\delta}=\infty$ and that for all $\delta\in\hsopenclosed{0,1}$
with $k\hsparen{\delta}\ge2$ it holds that
\begin{equation}\llabel{crossing}
 s_{k\hsparen{\delta}-1}<\hsabs{\ln\delta}\le s_{k\hsparen{\delta}}\dott
\end{equation}}
\argument{
 \lref{factorial-growth}; \lref{crossing};
 the fact that $\liminf_{\delta\to0}k\hsparen{\delta}=\infty$;
}{that
\begin{equation}\llabel{depth-scale}
 \limsup_{\delta\to0}\hsabs[\bigg]{\frac{\hsabs{\ln\delta}}{k\hsparen{\delta}\ln\hsparen{k\hsparen{\delta}}}-1}=0\dott
\end{equation}}
\argument{
 \lref{depth-scale};
 the fact that $\liminf_{\delta\to0}k\hsparen{\delta}=\infty$;
 the fact that $\limsup_{x\to\infty}\hsabs{\hsbrackets{\ln x}^{-1}\ln\hsparen{\ln x}}=0$;
 the fact that for all $x,y\in\hsparen{1,\infty}$ it holds that
 $\ln y=\ln x+\ln\hsparen{\ln x}+\ln\hsparen[\big]{y\hsbrackets{x\ln x}^{-1}}$;
}{that
\begin{equation}\llabel{log-scale}
 \limsup_{\delta\to0}\hsabs[\bigg]{\frac{\ln\hsabs{\ln\delta}}{\ln\hsparen{k\hsparen{\delta}}}-1}=0\dott
\end{equation}}
\argument{
 \lref{first-index}; \lref{depth-scale}; \lref{log-scale};
 the fact that $\liminf_{\delta\to0}k\hsparen{\delta}=\infty$;
}{\cref{lem:cost:depth.asymptotics,lem:cost:depth.sublinear}\dott}
\end{aproof}

\begin{athm}{lemma}{lem:cost:absorption}
Let $x,y,z,t\in\hsparen{0,\infty}$, $A\in\hsclosedopen{1,\infty}$ and let
$n\colon\hsopenclosed{0,1}\to\N$ satisfy for all $\delta\in\hsopenclosed{0,1}$ that
$n\hsparen{\delta}=2\min\hsset{k\in\N\colon xy^{2k}\le\delta k!}$ \cfload.
Then there exists $D\in\hsparen{0,\infty}$ such that for all $\delta\in\hsopenclosed{0,1}$, $K\in\hsbrackets{0,A-1}$ it holds that
\begin{equation}\llabel{eq:cost:absorption}
 \hsbrackets{A\hsparen{\hsparen{1+K}n\hsparen{\delta}}^z}^{n\hsparen{\delta}+1}\le D\delta^{-2z-t}.
\end{equation}
\cfout
\end{athm}
\begin{aproof}
Throughout this proof let $f\colon\hsopenclosed{0,1}\to\R$ satisfy for all $\delta\in\hsopenclosed{0,1}$ that
$f\hsparen{\delta}=\hsparen{n\hsparen{\delta}+1}\hsbrackets{\hsparen{1+z}\ln A+z\ln\hsparen{n\hsparen{\delta}}}$ \cfload.
\startnewargseq
\argument{
 the assumption that $z>0$;
 the assumption that $A\ge1$;
 the fact that for all $m\in\N$ it holds that $0\le\ln m\le m$;
}{that for all $\delta\in\hsopenclosed{0,1}$ it holds that
\begin{equation}\llabel{logarithmic-remainder}
 0\le f\hsparen{\delta}-zn\hsparen{\delta}\ln\hsparen{n\hsparen{\delta}}
 \le\hsbrackets{2\hsparen{1+z}\ln A+z}n\hsparen{\delta}\dott
\end{equation}}
\argument{
 \lref{logarithmic-remainder};
 the assumption that $z>0$;
 the assumption that $A\ge1$;
 the assumption that for all $\delta\in\hsopenclosed{0,1}$ it holds that $n\hsparen{\delta}=2\min\hsset{k\in\N\colon xy^{2k}\le\delta k!}$;
 \cref{lem:cost:depth.existence,lem:cost:depth.asymptotics,lem:cost:depth.sublinear} in \cref{lem:cost:depth}
 (applied with $c\curvearrowleft x$, $a\curvearrowleft y$ in the notation of \cref{lem:cost:depth});
}{that
\begin{equation}\llabel{majorant-limit}
 \limsup_{\delta\to0}\hsabs[\bigg]{\frac{f\hsparen{\delta}}{\hsabs{\ln\delta}}-2z}=0
\end{equation}
and that for all $s\in\hsopenclosed{0,1}$, $\varepsilon\in\hsbrackets{s,1}$ it holds that $f\hsparen{\varepsilon}\le f\hsparen{s}$\dott}
\argument{
 \lref{majorant-limit};
 the assumption that $t>0$;
}{that there exists $r\in\hsparen{0,1}$ which satisfies that for all $\delta\in\hsopenclosed{0,r}$ it holds that
\begin{equation}\llabel{small-tolerances}
 f\hsparen{\delta}\le\hsparen{2z+t}\hsabs{\ln\delta}\dott
\end{equation}}
\startnewargseq
\argument{
 \lref{small-tolerances};
 the fact that for all $\delta\in\hsbrackets{r,1}$ it holds that
 $f\hsparen{\delta}\le f\hsparen{r}$ and $\delta^{2z+t}\le1$;
 the fact that $f\hsparen{r}\ge0$;
 the fact that for all $\delta\in\hsopenclosed{0,1}$, $K\in\hsbrackets{0,A-1}$ it holds that
 $A\hsparen{\hsparen{1+K}n\hsparen{\delta}}^z\le A^{1+z}\hsparen{n\hsparen{\delta}}^z$;
}{that for all $\delta\in\hsopenclosed{0,1}$, $K\in\hsbrackets{0,A-1}$ it holds that
\begin{equation}\llabel{majorant}
 \begin{aligned}
 \delta^{2z+t}\hsbrackets{A\hsparen{\hsparen{1+K}n\hsparen{\delta}}^z}^{n\hsparen{\delta}+1}
 &\le\delta^{2z+t}e^{f\hsparen{\delta}}\\
 &\le\mathbf1_{\hsparen{0,r}}\hsparen{\delta}
 +e^{f\hsparen{r}}\mathbf1_{\hsbrackets{r,1}}\hsparen{\delta}\le e^{f\hsparen{r}}\dott
 \end{aligned}
\end{equation}}
\argument{\lref{majorant}; the fact that $e^{f\hsparen{r}}>0$;}{\lref{eq:cost:absorption}\dott}
\end{aproof}

\subsection{A modular work theorem}
\label{sec:cost:modular}

\begin{athm}{setting}{set:cost:family}
Assume \cref{set:cost:work}, let $\hsparen{\Omega,\mathcal S,\Prob}$ be a probability space,
let $T\in\hsparen{0,\infty}$, $\theta\in\hsparen{0,1}$, $M\in\hsclosedopen{1,\infty}$,
$L_0,L_1,L_3,L_4\in\R$,
for every $d\in\N$ let $u_d\colon\hsbrackets{0,T}\times\R^d\to\R$ be a function,
for every $d\in\N$, $\delta\in\hsopenclosed{0,1}$ let
$\Phi_{d,\delta}=\hsparen{\Phi_{d,\delta}\hsparen{t,x,\hsparen{y,p}}}_{\hsparen{t,x,y,p}\in\hsbrackets{0,T}\times\R^d\times\R\times\R^d}
\in C\hsparen{\hsbrackets{0,T}\times\R^d\times\R^{d+1},\R}$,
$g_{d,\delta}\in C^\infty\hsparen{\R^d,\R}$,
let $\mathbf{v}_{d,\delta}=\hsparen{\mathbf{v}_{d,\delta}\hsparen{t,x}}_{\hsparen{t,x}\in\hsbrackets{0,T}\times\R^d}
\colon\hsbrackets{0,T}\times\R^d\to\R$ be a \mildsolution\ solution of
$\hsparen{\Phi_{d,\delta},g_{d,\delta}}$,
and for every $j\in\N_0$ let
$\mathbf{v}_{d,\delta,j}=\hsparen{\mathbf{v}_{d,\delta,j}\hsparen{t,x}}_{\hsparen{t,x}\in\hsbrackets{0,T}\times\R^d}
\colon\hsbrackets{0,T}\times\R^d\to\R$ be measurable,
assume for all $d\in\N$, $\delta\in\hsopenclosed{0,1}$ that
\begin{equation}\llabel{eq:cost:modular-bias}
 \sup_{x\in\R^d}\hsabs{\mathbf{v}_{d,\delta}\hsparen{T,x}-u_d\hsparen{T,x}}\le\delta,
\end{equation}
assume for all $d\in\N$, $\delta\in\hsopenclosed{0,1}$, $t\in\hsbrackets{0,T}$,
$\alpha\in\hsparen{\N_0}^{2d+1}$, $\beta\in\hsparen{\N_0}^d$ that
$\Phi_{d,\delta}\hsparen{t,\cdot,\cdot}\in C^\infty\hsparen{\R^{2d+1},\R}$ and
\begin{equation}\llabel{family-smoothness}
 \sup_{s\in\hsbrackets{0,T}}\supnorm{\partial^\alpha\hsbrackets{\Phi_{d,\delta}\hsparen{s,\cdot,\cdot}}}_\infty
 +\supnorm{\partial^\beta g_{d,\delta}}_\infty<\infty,
\end{equation}
assume for all $d\in\N$, $\delta\in\hsopenclosed{0,1}$, $t\in\hsbrackets{0,T}$, $x\in\R^d$ that
$\supnorm{\Phi_{d,\delta}}_\infty\le L_0$,
$\lipconstant\hsparen{\Phi_{d,\delta}\hsparen{t,x,\cdot}}\le L_1$, 
\begin{equation}\llabel{family-data}
 \supnorm{g_{d,\delta}}_\infty\le L_3,
 \qquad\text{and}\qquad \supnorm{\grad{g_{d,\delta}}}_\infty\le L_4,
\end{equation}
assume for all $d\in\N$, $\delta\in\hsopenclosed{0,1}$, $j\in\N_0$, $t\in\hsbrackets{0,T}$ that
$\mathbf{v}_{d,\delta,0}=0$, $\mathbf{v}_{d,\delta,j}\hsparen{t,\cdot}\in C^1\hsparen{\R^d,\R}$, and
\begin{equation}\llabel{family-picard}
 \mathbf{v}_{d,\delta,j+1}\hsparen{t,\cdot}=\heatP_t g_{d,\delta}
 +\int_0^t\heatP_{t-s}\Phi_{d,\delta}\hsparen{s,\cdot,
 \hsparen{\mathbf{v}_{d,\delta,j}\hsparen{s,\cdot},\hsparen{\grad[x]{\mathbf{v}_{d,\delta,j}}}\hsparen{s,\cdot}}}\dd s,
\end{equation}
for every $n\in\N$ let $\mathfrak e_n\in\R$ satisfy
\begin{equation}\llabel{terminal-picard-bound}
 \mathfrak e_n=\hsbrackets[\bigg]{\hsparen{L_3+TL_0}^2+\hsparen[\bigg]{L_4+2L_0\sqrt{\frac{T}{\pi}}}^2}^{1/2}
 \hsparen{L_1}^n\sum_{k=0}^{n-1}\binom{n-1}{k}\frac{T^{n-k/2}}{\Gamma\hsparen{1+n-2^{-1}k}},
\end{equation}
for every $d,n\in\N$, $\delta\in\hsopenclosed{0,1}$ let
$X_{d,\delta,n}\colon\R^d\times\Omega\to\R$ be measurable,
assume for all $d,n\in\N$, $\delta\in\hsopenclosed{0,1}$, $x\in\R^d$ that
\begin{equation}\llabel{root-moments}
 \E\hsbrackets{X_{d,\delta,n}\hsparen{x}}=\mathbf{v}_{d,\delta,n}\hsparen{T,x}
 \qquad\text{and}\qquad
 \LpNorm{X_{d,\delta,n}\hsparen{x}}_{L^{2-\theta}\hsparen{\Prob;\R}}\le M,
\end{equation}
let $\mathbb I=\N\times\hsopenclosed{0,1}\times\N$,
$\Theta=\bigcup_{m=1}^\infty\hsparen{\N_0}^m$,
for every $d\in\N$, $\delta\in\hsopenclosed{0,1}$ let $P_{d,\delta}\in\hsclosedopen{0,\infty}$,
$D_{d,\delta}\in\hsclosedopen{1,\infty}$,
for every $a\in\mathbb I$ let $\Lambda_a\in\hsclosedopen{2,\infty}$
and let $K_a\colon\Omega\to\hsbrackets{0,\infty}$ be measurable,
assume for all $a=\hsparen{d,\delta,n}\in\mathbb I$ that
\begin{equation}\llabel{root-charge}
 \E\hsbrackets{K_a}\le3D_{d,\delta}\hsparen{\Lambda_a}^{n+1},
\end{equation}
for every $d,n\in\N$, $\delta\in\hsopenclosed{0,1}$ let
$\mathsf{Plan}_{d,\delta,n}\colon\hsbrackets{0,T}\times\R^d\times\R^d\times\Omega\to
\hsparen{\hsset{\hsparen{\varnothing,0}}\cup\hsparen{\Theta\times\hsclosedopen{1,\infty}}}^\N$ be a function
and let $p_{d,\delta,n}\in\mathsf{Procedure}$ satisfy $\mathsf{Seed}_{p_{d,\delta,n}}=\Omega$,
$\mathsf{OutDim}_{p_{d,\delta,n}}=2d+2$, and
\begin{equation}\llabel{root-input}
 \mathsf{Input}_{p_{d,\delta,n}}=\hsset{\hsparen{t}\mathbin{\tupleconcat}x\mathbin{\tupleconcat}e
 \colon t\in\hsbrackets{0,T},\ x,e\in\R^d},
\end{equation}
assume for all $a=\hsparen{d,\delta,n}\in\mathbb I$, $t\in\hsopenclosed{0,T}$, $x,e\in\R^d$ that
$K_a=\sum_{k=1}^\infty\coord{\coord{\mathsf{Plan}_{d,\delta,n}\hsparen{T,0,0}}{k}}{2}$ and
\begin{equation}\llabel{root-schedule}
 \mathsf{Plan}_{d,\delta,n}\hsparen{t,x,e}=\mathsf{Plan}_{d,\delta,n}\hsparen{T,0,0},
\end{equation}
for every $a=\hsparen{d,\delta,n}\in\mathbb I$ let
$\mathbf b_a\colon\mathsf{State}_{p_{d,\delta,n}}\to\hsset{\varnothing}\cup\hsparen{\Theta\times\hsclosedopen{0,\infty}}$ be a function,
for every $a=\hsparen{d,\delta,n}\in\mathbb I$, $\eta\in\hsbrackets{0,T}\times\R^d\times\R^d$, $\omega\in\Omega$ let
$\mathfrak r_{a,\eta,\omega}=\hsparen{\mathfrak r_{a,\eta,\omega,0},\mathfrak r_{a,\eta,\omega,1},\ldots}\in\hsparen{\N_0}^{\N_0}$ satisfy $\mathfrak r_{a,\eta,\omega,0}=0$,
assume for all $a=\hsparen{d,\delta,n}\in\mathbb I$, $\eta=\hsparen{t,x,e}\in\hsbrackets{0,T}\times\R^d\times\R^d$, $\omega\in\Omega$,
$k\in\N$, $y\in\mathsf{Input}_{p_{d,\delta,n}}$, $s,v\in\N_0$, $m\in\N_0\cup\hsset{\infty}$ with
$y=\hsparen{t}\mathbin{\tupleconcat}x\mathbin{\tupleconcat}e$, $s=\mathfrak r_{a,\eta,\omega,k-1}$, $v=\mathfrak r_{a,\eta,\omega,k}$,
and $m=\mathsf{length}_{p_{d,\delta,n}}\hsparen{y,\omega}$ that
\begin{equation}\llabel{schedule-blocks}
 \begin{gathered}
 v=\min\hsparen[\big]{\hsset{m}\cup\hsset{h\in\N\colon\hsparen{s<h}\land
 \hsparen{\mathbf b_a\hsparen{\mathsf{path}_{p_{d,\delta,n}}\hsparen{y,\omega,h}}\ne\varnothing}}},\\
 \coord{\mathsf{Plan}_{d,\delta,n}\hsparen{t,x,e,\omega}}{k}
 =\begin{cases}
 \mathbf b_a\hsparen{\mathsf{path}_{p_{d,\delta,n}}\hsparen{y,\omega,s}}&\colon s<m\\
 \hsparen{\varnothing,0}&\colon s=m,
 \end{cases}\\
 \text{and}\qquad
 \sum_{h=s}^{v-1}\mathsf{fee}_{p_{d,\delta,n}}\hsparen{y,\omega,h}
 \le\coord{\coord{\mathsf{Plan}_{d,\delta,n}\hsparen{t,x,e,\omega}}{k}}{2},
 \end{gathered}
\end{equation}
assume for all $a=\hsparen{d,\delta,n}\in\mathbb I$, $x\in\R^d$, $\omega\in\Omega$ with
$\mathsf{length}_{p_{d,\delta,n}}\hsparen{\hsparen{T}\mathbin{\tupleconcat}x\mathbin{\tupleconcat}0_{\R^d},\omega}<\infty$ that
\begin{equation}\llabel{root-output}
 \coord{\mathsf{Result}_{p_{d,\delta,n}}\hsparen{\hsparen{T}\mathbin{\tupleconcat}x\mathbin{\tupleconcat}0_{\R^d},\omega}}{1}
 =X_{d,\delta,n}\hsparen{x,\omega},
\end{equation}
assume for all $d,n\in\N$, $\delta\in\hsopenclosed{0,1}$, $x,e\in\R^d$, $\omega\in\Omega$ that
$\work\hsparen{\mathsf{record}_{p_{d,\delta,n}}\hsparen{\hsparen{0}\mathbin{\tupleconcat}x\mathbin{\tupleconcat}e,\omega}}\le D_{d,\delta}$,
for every $a=\hsparen{d,\delta,n}\in\mathbb I$ let $F_a\colon\R^d\times\hsbrackets{0,1}\to\R$ and
$\Psi_a\colon\hsbrackets{0,1}\to\hsbrackets{0,\infty}$ be measurable,
for every $a\in\mathbb I$ let $\zeta_{a,l}\colon\Omega\to\hsbrackets{0,1}$, $l\in\N$, be \iid\ uniformly distributed \RVs,
assume for all $a=\hsparen{d,\delta,n}\in\mathbb I$, $x\in\R^d$ that
\begin{equation}\llabel{replica-law}
 \hsparen{F_a\hsparen{x,\zeta_{a,1}},\Psi_a\hsparen{\zeta_{a,1}}}_*\hsparen{\Prob}
 =\hsparen{X_{d,\delta,n}\hsparen{x},K_a}_*\hsparen{\Prob},
\end{equation}
for every $a\in\mathbb I$, $l\in\N_0$ let $R_{a,l}\in\mathsf{Procedure}$,
assume for all $a=\hsparen{d,\delta,n}\in\mathbb I$ that $R_{a,0}=p_{d,\delta,n}$,
for every $a\in\mathbb I$, $l\in\N$ let $\mu_{a,l}\subseteq\hsset{1,2,\ldots,\mathsf{Lines}_{R_{a,l}}}$
and let $\ell_{a,l}\in\hsset{1,2,\ldots,\mathsf{Reg}_{R_{a,l}}}$,
assume for all $a=\hsparen{d,\delta,n}\in\mathbb I$, $l\in\N$ that
$\mathsf{Input}_{R_{a,l}}=\R^d$, $\mathsf{Seed}_{R_{a,l}}=\Omega$, $\mathsf{OutDim}_{R_{a,l}}=1$, and
\begin{equation}\llabel{replica-metadata}
 \mathsf{Data}_{R_{a,l}}=\mathsf{Data}_{R_{a,1}},
\end{equation}
for every $a=\hsparen{d,\delta,n}\in\mathbb I$ let $\mathcal F_a$ be a set of real-valued functions,
let $\mathcal I_a$ be a set, and let
$\mathcal J_a\subseteq\mathsf{Procedure}$ satisfy $\hsset{p_{d,\delta,n}}\cup\hsset{R_{a,l}\colon l\in\N}\subseteq\mathcal J_a$,
assume for all $a\in\mathbb I$, $r\in\mathcal J_a$ that $\mathsf{Seed}_r=\Omega$ and
$\mathsf{Oracle}_r\subseteq\hsset{8,9,10,11}\times\mathcal I_a$,
assume for all $a\in\mathbb I$, $r\in\mathcal J_a$, $\beta=\hsparen{\beta_1,\beta_2}\in\mathsf{Oracle}_r$,
$y\in\mathsf{domain}_{\hsparen{r,\beta}}$, $\omega\in\Omega$ with $\beta_1\in\hsset{8,9,10}$ that
$\mathsf{width}_{\hsparen{r,\beta}}=1$ and $\mathsf{tariff}_{\hsparen{r,\beta}}\hsparen{\omega,y}=1$,
assume for all $a\in\mathbb I$, $r\in\mathcal J_a$, $\beta=\hsparen{\beta_1,\beta_2}\in\mathsf{Oracle}_r$,
$y\in\mathsf{domain}_{\hsparen{r,\beta}}$ with $\beta_1\in\hsset{8,9}$ that
$\mathsf{value}_{\hsparen{r,\beta}}\hsparen{\cdot,y}$ is measurable and that there exist
$z\in\R$, $s\in\hsparen{0,\infty}$ such that
\begin{equation}\llabel{draw-laws}
 \hsparen{\mathsf{value}_{\hsparen{r,\beta}}\hsparen{\cdot,y}}_*\hsparen{\Prob}
 =\begin{cases}
 \mathcal N\hsparen{z,s^2}&\colon \beta_1=8\\
 \operatorname{Unif}\hsparen{\hsbrackets{z,z+s}}&\colon \beta_1=9,
 \end{cases}
\end{equation}
let $N\in\mathcal S$ satisfy $\Prob\hsparen{N}=0$,
assume for all $a=\hsparen{d,\delta,n}\in\mathbb I$, $y\in\mathsf{Input}_{p_{d,\delta,n}}$, $\omega\in\Omega\backslash N$,
$s\in\hsset{1,2,\ldots,\mathsf{Lines}_{p_{d,\delta,n}}}$ with
$\coord{\mathsf{op}_{p_{d,\delta,n},s}}{1}=7$ and $\coord{\mathsf{op}_{p_{d,\delta,n},s}}{2}\in\hsset{8,9}\times\mathcal I_a$
that $\#\hsset{k\in\N_0\colon\coord{\mathsf{path}_{p_{d,\delta,n}}\hsparen{y,\omega,k}}{1}=s}<\infty$,
assume for all $a\in\mathbb I$, $r\in\mathcal J_a$, $\beta\in\mathsf{Oracle}_r\cap\hsparen{\hsset{10}\times\mathcal I_a}$
that there exists $f\in\mathcal F_a$ with $\mathsf{domain}_{\hsparen{r,\beta}}\subseteq\operatorname{dom}\hsparen{f}$
such that for all $y\in\mathsf{domain}_{\hsparen{r,\beta}}$, $\omega\in\Omega$ it holds that
$\mathsf{value}_{\hsparen{r,\beta}}\hsparen{\omega,y}=f\hsparen{y}$,
assume for all $a\in\mathbb I$, $r\in\mathcal J_a$, $\beta\in\mathsf{Oracle}_r\cap\hsparen{\hsset{11}\times\mathcal I_a}$
that there exists $q\in\mathcal J_a$ with $\mathsf{Oracle}_q\subseteq\hsset{8,9,10}\times\mathcal I_a$,
$\mathsf{Dim}_q=\mathsf{arity}_{\hsparen{r,\beta}}$, $\mathsf{OutDim}_q=\mathsf{width}_{\hsparen{r,\beta}}$,
and $\mathsf{domain}_{\hsparen{r,\beta}}\subseteq\mathsf{Input}_q$ such that for all
$y\in\mathsf{domain}_{\hsparen{r,\beta}}$, $\omega\in\Omega$ it holds that
\begin{equation}\llabel{supplied-evaluation}
 \mathsf{Result}_q\hsparen{y,\omega}=\mathsf{value}_{\hsparen{r,\beta}}\hsparen{\omega,y}
 \qquad\text{and}\qquad
 \work\hsparen{\mathsf{record}_q\hsparen{y,\omega}}\le\mathsf{tariff}_{\hsparen{r,\beta}}\hsparen{\omega,y},
\end{equation}
for every $a=\hsparen{d,\delta,n}\in\mathbb I$, $l\in\N$, $k\in\N_0$ let
$\kappa_{a,l,k}\colon\R^d\times\Omega\to\hsclosedopen{0,\infty}$ satisfy for all $x\in\R^d$, $\omega\in\Omega$ that
\begin{equation}\llabel{step-allowance}
 \kappa_{a,l,k}\hsparen{x,\omega}
 =\mathbf1_{\mu_{a,l}}\hsparen[\big]{\coord{\mathsf{path}_{R_{a,l}}\hsparen{x,\omega,k}}{1}}
 \max\hsset[\big]{1,\coord{\coord{\mathsf{path}_{R_{a,l}}\hsparen{x,\omega,k}}{2}}{\ell_{a,l}}},
\end{equation}
assume for all $a=\hsparen{d,\delta,n}\in\mathbb I$, $l,m\in\N$, $x\in\R^d$, $\omega\in\Omega$ that
$\sum_{k=0}^\infty\kappa_{a,l,k}\hsparen{x,\omega}=\Psi_a\hsparen{\zeta_{a,l}\hsparen{\omega}}$ and
\begin{equation}\llabel{prefix-work}
 \sum_{k=0}^{m-1}\mathsf{fee}_{R_{a,l}}\hsparen{x,\omega,k}\le\sum_{k=0}^{m-1}\kappa_{a,l,k}\hsparen{x,\omega},
\end{equation}
assume for all $a=\hsparen{d,\delta,n}\in\mathbb I$, $l\in\N$, $x\in\R^d$, $\omega\in\Omega$
with $\Psi_a\hsparen{\zeta_{a,l}\hsparen{\omega}}<\infty$ that $\mathsf{length}_{R_{a,l}}\hsparen{x,\omega}<\infty$ and
\begin{equation}\llabel{replica-output}
 \mathsf{Result}_{R_{a,l}}\hsparen{x,\omega}=\hsparen{F_a\hsparen{x,\zeta_{a,l}\hsparen{\omega}}},
\end{equation}
for every $a\in\mathbb I$, $l\in\N_0$ let $\nu_{a,l}\in\N_0$, let $\gamma_{a,l}\colon\Omega\to\mathcal V_{\nu_{a,l}}$ be a function,
let $S_{a,l}\in\mathcal J_a$, and assume for all $y\in\mathsf{Input}_{R_{a,l}}$, $\omega\in\Omega$,
$z\in\mathcal V_{\mathsf{Dim}_{R_{a,l}}+\nu_{a,l}}$ with $z=y\mathbin{\tupleconcat}\gamma_{a,l}\hsparen{\omega}$ that
$z\in\mathsf{Input}_{S_{a,l}}$, $\mathsf{Result}_{S_{a,l}}\hsparen{z,\omega}=\mathsf{Result}_{R_{a,l}}\hsparen{y,\omega}$, and
\begin{equation}\llabel{prepared-input}
 \mathsf{record}_{S_{a,l}}\hsparen{z,\omega}=\mathsf{record}_{R_{a,l}}\hsparen{y,\omega},
\end{equation}
and for every $a=\hsparen{d,\delta,n}\in\mathbb I$, $m\in\N_0$ let $Q_{a,m}\in\mathcal J_a$ satisfy
$\mathsf{Input}_{Q_{a,m}}=\hsset{\varnothing}$ and assume for all $\omega\in\Omega$ that
\begin{equation}\llabel{preparation}
 \mathsf{Result}_{Q_{a,m}}\hsparen{\varnothing,\omega}
 =\gamma_{a,0}\hsparen{\omega}\mathbin{\tupleconcat}\mathop{\tupleconcat}\nolimits_{l=1}^{m}\gamma_{a,l}\hsparen{\omega}
 \qquad\text{and}\qquad
 \work\hsparen{\mathsf{record}_{Q_{a,m}}\hsparen{\varnothing,\omega}}\le P_{d,\delta}\ifnocf.
\end{equation}
\cfload[.]
\end{athm}

\begin{athm}{theorem}{thm:cost:modular}
Assume \cref{set:cost:family}, let $\xi\colon\hsopenclosed{0,1}\to\N$ satisfy for all $s\in\hsopenclosed{0,1}$ that
$\xi\hsparen{s}=2\min\hsset{k\in\N\colon\mathfrak e_{2k}\le s}$, and let $b_0\in\hsclosedopen{1,\infty}$ satisfy
\begin{equation}\llabel{work-constant}
 b_0=3\hsparen{10^{6(2-\theta)/(1-\theta)+24}}M^{(2-\theta)/(1-\theta)}\hsparen{1+\ln M}\ifnocf.
\end{equation}
\cfload[.]
Then there exist $b_1,b_2\in\hsclosedopen{1,\infty}$ and
$\hsparen{U_{d,\delta,\rho,n},\mathcal T_{d,\delta,\rho,n}}
\in\R^{\R^d\times\Omega}\times\hsparen{\mathsf{Trace}\backslash\hsset{\infty}}^{\R^d\times\Omega}$,
$\hsparen{d,\delta,\rho,n}\in\N\times\hsopenclosed{0,1}^2\times\N$,
such that
\begin{enumerate}[label=(\roman*)]
\item\llabel{picard} it holds for all $d,n\in\N$, $\delta\in\hsopenclosed{0,1}$ that
$\sup_{x\in\R^d}\hsabs{\mathbf{v}_{d,\delta,n}\hsparen{T,x}-\mathbf{v}_{d,\delta}\hsparen{T,x}}
\le\mathfrak e_n\le\frac{b_1 \hsparen{b_2}^n}{\Gamma\hsparen{1+n/2}}$,
\item\llabel{finite} it holds for all $d,n\in\N$, $\delta,\rho\in\hsopenclosed{0,1}$ that
$U_{d,\delta,\rho,n}$ is measurable and that $U_{d,\delta,\rho,n}$ has a \finiteseed,
\item\llabel{evaluation} for all $a=\hsparen{d,\delta,n}\in\mathbb I$, $\rho\in\hsopenclosed{0,1}$
there exist $l\in\N$, $\mathbf q\in\mathsf{Procedure}$ with $\mathsf{Input}_{\mathbf q}=\R^d$,
$\mathsf{Seed}_{\mathbf q}=\Omega$, and $\mathsf{Data}_{\mathbf q}=\mathsf{Data}_{R_{a,1}}$ such that for all $x\in\R^d$, $\omega\in\Omega$ it holds that
$\mathsf{Result}_{\mathbf q}\hsparen{x,\omega}=\hsparen{U_{d,\delta,\rho,n}\hsparen{x,\omega}}$,
$\mathcal T_{d,\delta,\rho,n}\hsparen{x,\omega}
=\mathsf{record}_{Q_{a,l}}\hsparen{\varnothing,\omega}\diamond\mathsf{record}_{\mathbf q}\hsparen{x,\omega}$, and
$\work\hsparen{\mathsf{record}_{\mathbf q}\hsparen{x,\omega}}
\le b_0\max\hsset{1,\E\hsbrackets{K_a}}\rho^{-\hsparen{2-\theta}/\hsparen{1-\theta}}\hsparen{1+\hsabs{\ln\rho}}$,
\item\llabel{error} it holds for all $d,n\in\N$, $\delta,\rho\in\hsopenclosed{0,1}$ that
$\sup_{x\in\R^d}\LpNorm{U_{d,\delta,\rho,n}\hsparen{x}-u_d\hsparen{T,x}}_{L^2\hsparen{\Prob;\R}}
\le\delta+\mathfrak e_n+\sqrt2\rho$,
\item\llabel{work} it holds for all $d,n\in\N$, $\delta,\rho\in\hsopenclosed{0,1}$ that
$\sup_{x\in\R^d,\,\omega\in\Omega}\work\hsparen{\mathcal T_{d,\delta,\rho,n}\hsparen{x,\omega}}
\le P_{d,\delta}+b_0D_{d,\delta}\rho^{-\hsparen{2-\theta}/\hsparen{1-\theta}}\hsparen{1+\hsabs{\ln\rho}}\hsparen{\Lambda_{\hsparen{d,\delta,n}}}^{n+1}$,
\item\llabel{accuracy} it holds for all $d\in\N$, $\varepsilon\in\hsopenclosed{0,1}$ that
$\sup_{x\in\R^d}\LpNorm{U_{d,\varepsilon/8,\varepsilon/8,\xi\hsparen{\varepsilon/8}}\hsparen{x}-u_d\hsparen{T,x}}_{L^2\hsparen{\Prob;\R}}\le\varepsilon$,
and
\item\llabel{polynomial} for all $\alpha\in\hsclosedopen{0,\infty}$, $b\in\hsclosedopen{2,\infty}$, $\eta\in\hsparen{0,\infty}$ with
\setlength{\rightskip}{0pt plus 2em}%
$\forall\,d,n\in\N,\ \delta\in\hsopenclosed{0,1}\colon\Lambda_{\hsparen{d,\delta,n}}\le b n^\alpha$
there exists $c_2\in\hsparen{0,\infty}$ such that for all $d\in\N$, $\varepsilon\in\hsopenclosed{0,1}$ it holds that
$\sup_{x\in\R^d,\,\omega\in\Omega}\work\hsparen{\mathcal T_{d,\varepsilon/8,\varepsilon/8,\xi\hsparen{\varepsilon/8}}\hsparen{x,\omega}}
\allowbreak\le P_{d,\varepsilon/8}+c_2D_{d,\varepsilon/8}\varepsilon^{-\hsparen{\hsparen{2-\theta}/\hsparen{1-\theta}+2\alpha+\eta}}$.
\end{enumerate}
\cfout
\end{athm}
\begin{aproof}
Throughout this proof let
$b_1=\max\hsset{1,\hsbrackets{\hsparen{L_3+TL_0}^2+\hsparen{L_4+2L_0\sqrt{T/\pi}}^2}^{1/2}}$
and $b_2=\max\hsset{1,L_1\hsparen{T+\sqrt T}}$ \cfload.
\startnewargseq
\argument{
 \cref{set:cost:family.family-smoothness}; \cref{set:cost:family.family-data}; \cref{set:cost:family.family-picard};
 \cref{set:cost:family.terminal-picard-bound};
 the assumption that for all $d\in\N$, $\delta\in\hsopenclosed{0,1}$ the function $\mathbf{v}_{d,\delta}$ is a
 \mildsolution\ solution of $\hsparen{\Phi_{d,\delta},g_{d,\delta}}$;
 the assumption that for all $d\in\N$, $\delta\in\hsopenclosed{0,1}$, $j\in\N_0$ the function $\mathbf{v}_{d,\delta,j}$ is measurable;
 the mean value theorem;
 \cref{lem:analytic:picard-h.mixed-value} in \cref{lem:analytic:picard-h}
 (applied for every $a=\hsparen{d,\delta,n}\in\mathbb I$, $x\in\R^d$ with
 $d\curvearrowleft d$, $T\curvearrowleft T$, $L_1\curvearrowleft L_0$, $L_2\curvearrowleft L_1$,
 $L_3\curvearrowleft L_3$, $L_4\curvearrowleft L_4$,
 $R\curvearrowleft\hsbrackets{\hsparen{L_3+TL_0}^2+\hsparen{L_4+2L_0\sqrt{T/\pi}}^2}^{1/2}$,
 $A\curvearrowleft\max\hsset{1,L_1\hsparen{\sqrt\pi T+\sqrt T}}$, $t\curvearrowleft T$, $x\curvearrowleft x$, $n\curvearrowleft n$,
 $\Phi\curvearrowleft\Phi_{d,\delta}$, $g\curvearrowleft g_{d,\delta}$, $u\curvearrowleft \mathbf{v}_{d,\delta}$,
 $\hsparen{v_j}_{j\in\N_0}\curvearrowleft\hsparen{\mathbf{v}_{d,\delta,j}}_{j\in\N_0}$ in the notation of \cref{lem:analytic:picard-h});
 the fact that for all $n\in\N$, $k\in\N_0\cap\hsclosedopen{0,n}$ it holds that
 $\Gamma\hsparen{1+n/2}\le\Gamma\hsparen{1+n-k/2}$;
 the fact that for all $n\in\N$ it holds that
 $\sum_{k=0}^{n-1}\binom{n-1}{k}T^{n-k/2}
 =T\hsparen{T+\sqrt T}^{n-1}\le\hsparen{T+\sqrt T}^n$;
}{\cref{thm:cost:modular.picard}\dott}

\begingroup\setlength{\rightskip}{0pt plus 2em}%
In the following for every $\rho\in\hsopenclosed{0,1}$ let $N_\rho=\hsceil{\hsparen{32M/\rho}^{\hsparen{2-\theta}/\hsparen{1-\theta}}}$,
$h_\rho=\min\hsset{k\in\hsset{1,3,5,\ldots}\colon 2^k\rho^4\ge16M^4}$,
$I_\rho=\hsset{1,2,\ldots,h_\rho}\times\hsset{1,2,\ldots,N_\rho}$,
for every $\rho\in\hsopenclosed{0,1}$, $\hsparen{i,j}\in I_\rho$ let $s_{\rho,i,j}=\hsparen{i-1}N_\rho+j$,
for every $a=\hsparen{d,\delta,n}\in\mathbb I$, $\rho\in\hsopenclosed{0,1}$,
$i\in\hsset{1,2,\ldots,h_\rho}$ let
$W_{a,\rho,i}\colon\R^d\times\Omega\to\R$ satisfy for all $x\in\R^d$, $\omega\in\Omega$ that
\begin{equation}\llabel{capped-block}
 W_{a,\rho,i}\hsparen{x,\omega}
 =\frac{1}{N_\rho}
 \textstyle \mathbf1_{\hsbrackets{0,\hsceil{16N_\rho\max\hsset{1,\E\hsbrackets{K_a}}}}}
 \hsparen[\bigg]{\sum\limits_{j=1}^{N_\rho}\Psi_a\hsparen{\zeta_{a,s_{\rho,i,j}}\hsparen{\omega}}}
 \sum\limits_{j=1}^{N_\rho}F_a\hsparen{x,\zeta_{a,s_{\rho,i,j}}\hsparen{\omega}},
\end{equation}
\endgroup%
and for every $a=\hsparen{d,\delta,n}\in\mathbb I$, $\rho\in\hsopenclosed{0,1}$ let
$U_{d,\delta,\rho,n}\colon\R^d\times\Omega\to\R$ satisfy for all $x\in\R^d$ that
\begin{equation}\llabel{capped-field}
 U_{d,\delta,\rho,n}\hsparen{x}
 =\operatorname{median}\hsparen{W_{a,\rho,1}\hsparen{x},W_{a,\rho,2}\hsparen{x},\ldots,W_{a,\rho,h_\rho}\hsparen{x}}\ifnocf.
\end{equation}
\cfload[.]
\startnewargseq
\argument{
 \cref{set:cost:work.evaluation-work};
 \cref{set:cost:family.root-moments}; \cref{set:cost:family.root-charge};
 \cref{set:cost:family.replica-law};
 \cref{set:cost:family.replica-metadata}; \cref{set:cost:family.step-allowance};
 \cref{set:cost:family.prefix-work}; \cref{set:cost:family.replica-output};
 \lref{work-constant}; \lref{capped-block}; \lref{capped-field};
 the assumption that $M\ge1$;
 the fact that for all $\rho\in\hsopenclosed{0,1}$ it holds that
 $1+\ln\hsparen{M/\rho}\le\hsparen{1+\ln M}\hsparen{1+\hsabs{\ln\rho}}$;
 the assumption that for all $a\in\mathbb I$ the variables $\zeta_{a,l}$, $l\in\N$, are \iid[];
 the assumption that for all $a\in\mathbb I$ the functions $F_a$ and $\Psi_a$ are measurable;
 the fact that for all $\rho\in\hsopenclosed{0,1}$ it holds that $s_{\rho,1,1}=1$ and that
 $I_\rho\ni\hsparen{i,j}\mapsto s_{\rho,i,j}\in\hsset{1,2,\ldots,h_\rho N_\rho}$ is bijective;
 \cref{lem:cost:cap.error,lem:cost:cap.procedure,lem:cost:cap.work} in \cref{lem:cost:cap}
 (applied for every $a=\hsparen{d,\delta,n}\in\mathbb I$, $\rho\in\hsopenclosed{0,1}$ with
 $\hsparen{\Omega,\mathcal F,\Prob}\curvearrowleft\hsparen{\Omega,\mathcal S,\Prob}$, $d\curvearrowleft d$,
 $p\curvearrowleft2-\theta$, $M\curvearrowleft M$, $L\curvearrowleft\max\hsset{1,\E\hsbrackets{K_a}}$, $\delta\curvearrowleft\rho$,
 $\varphi\curvearrowleft\mathrm{id}_{\R}$, $q\curvearrowleft\hsparen{2-\theta}/\hsparen{1-\theta}$,
 $n_1\curvearrowleft N_\rho$, $n_2\curvearrowleft\hsceil{16N_\rho\max\hsset{1,\E\hsbrackets{K_a}}}$, $n_3\curvearrowleft h_\rho$,
 $N\curvearrowleft N_\rho$, $Q\curvearrowleft\hsceil{16N_\rho\max\hsset{1,\E\hsbrackets{K_a}}}$, $h\curvearrowleft h_\rho$,
 $I\curvearrowleft I_\rho$, $Z\curvearrowleft X_{d,\delta,n}$, $\mathcal K\curvearrowleft K_a$,
 $\hsparen{Y_{i,j}}_{\hsparen{i,j}\in I}\curvearrowleft
 \hsparen{\R^d\times\Omega\ni\hsparen{x,\omega}\mapsto
 F_a\hsparen{x,\zeta_{a,s_{\rho,i,j}}\hsparen{\omega}}\in\R}_{\hsparen{i,j}\in I_\rho}$,
 $\hsparen{\xi_{i,j}}_{\hsparen{i,j}\in I}\curvearrowleft
 \hsparen{\Psi_a\circ\zeta_{a,s_{\rho,i,j}}}_{\hsparen{i,j}\in I_\rho}$,
 $\hsparen{R_{i,j}}_{\hsparen{i,j}\in I}\curvearrowleft\hsparen{R_{a,s_{\rho,i,j}}}_{\hsparen{i,j}\in I_\rho}$,
 $\hsparen{J_{i,j}}_{\hsparen{i,j}\in I}\curvearrowleft\hsparen{\mu_{a,s_{\rho,i,j}}}_{\hsparen{i,j}\in I_\rho}$,
 $\hsparen{\ell_{i,j}}_{\hsparen{i,j}\in I}\curvearrowleft\hsparen{\ell_{a,s_{\rho,i,j}}}_{\hsparen{i,j}\in I_\rho}$,
 $\hsparen{\lambda_{i,j,k}}_{\hsparen{i,j}\in I,\,k\in\N_0}\curvearrowleft
 \hsparen{\kappa_{a,s_{\rho,i,j},k}}_{\hsparen{i,j}\in I_\rho,\,k\in\N_0}$,
 $\hsparen{A_1,A_2,\ldots,A_h}\curvearrowleft
 \hsparen{\hsset{\omega\in\Omega\colon
 \sum_{j=1}^{N_\rho}\Psi_a\hsparen{\zeta_{a,s_{\rho,i,j}}\hsparen{\omega}}>
 \hsceil{16N_\rho\max\hsset{1,\E\hsbrackets{K_a}}}}}_{i\in\hsset{1,2,\ldots,h_\rho}}$,
 $\hsparen{V_1,V_2,\ldots,V_h}\curvearrowleft
 \hsparen{\R^d\times\Omega\ni\hsparen{x,\omega}\mapsto
 \frac{1}{N_\rho}\sum_{j=1}^{N_\rho}F_a\hsparen{x,\zeta_{a,s_{\rho,i,j}}\hsparen{\omega}}\in\R}_{i\in\hsset{1,2,\ldots,h_\rho}}$,
 $\hsparen{X_1,X_2,\ldots,X_h}\curvearrowleft\hsparen{W_{a,\rho,1},W_{a,\rho,2},\ldots,W_{a,\rho,h_\rho}}$,
 $\Phi\curvearrowleft U_{d,\delta,\rho,n}$ in the notation of \cref{lem:cost:cap});
}{that for all $a=\hsparen{d,\delta,n}\in\mathbb I$, $\rho\in\hsopenclosed{0,1}$ there exists $\mathbf q_{a,\rho}\in\mathsf{Procedure}$
with $\mathsf{Input}_{\mathbf q_{a,\rho}}=\R^d$, $\mathsf{Seed}_{\mathbf q_{a,\rho}}=\Omega$,
and $\mathsf{Data}_{\mathbf q_{a,\rho}}=\mathsf{Data}_{R_{a,1}}$
which satisfies for all $x\in\R^d$, $\omega\in\Omega$ that
$\mathsf{Result}_{\mathbf q_{a,\rho}}\hsparen{x,\omega}=\hsparen{U_{d,\delta,\rho,n}\hsparen{x,\omega}}$,
$\LpNorm{U_{d,\delta,\rho,n}\hsparen{x}-\E\hsbrackets{X_{d,\delta,n}\hsparen{x}}}_{L^2\hsparen{\Prob;\R}}\le\sqrt2\rho$, and
\begin{equation}\llabel{root-cap}
 \work\hsparen{\mathsf{record}_{\mathbf q_{a,\rho}}\hsparen{x,\omega}}
 \le\frac{b_0\max\hsset{1,\E\hsbrackets{K_a}}}{3}\rho^{-\hsparen{2-\theta}/\hsparen{1-\theta}}\hsparen{1+\hsabs{\ln\rho}}\dott
\end{equation}}
In the following for every $a=\hsparen{d,\delta,n}\in\mathbb I$, $\rho\in\hsopenclosed{0,1}$ let
$f_{a,\rho}\colon\R^d\times\R^{h_\rho N_\rho}\to\R$ satisfy for all $x\in\R^d$,
$y=\hsparen{y_1,\ldots,y_{h_\rho N_\rho}}\in\R^{h_\rho N_\rho}$ that
\begin{multline}\llabel{seed-function}
 f_{a,\rho}\hsparen{x,y}={}\\
 \textstyle \operatorname{median}\hsparen[\bigg]{
 \hsparen[\bigg]{\frac{1}{N_\rho}\sum\limits_{j=1}^{N_\rho}F_a\hsparen{x,\clip_{0,1}\hsparen{y_{s_{\rho,i,j}}}}
 \mathbf1_{\hsbrackets{0,\hsceil{16N_\rho\max\hsset{1,\E\hsbrackets{K_a}}}}}
 \hsparen[\bigg]{\sum\limits_{k=1}^{N_\rho}\Psi_a\hsparen{\clip_{0,1}\hsparen{y_{s_{\rho,i,k}}}}}}_{i=1}^{h_\rho}}\ifnocf.
\end{multline}
\cfload[.]
\startnewargseq
\argument{
 \lref{capped-block}; \lref{capped-field}; \lref{seed-function};
 the assumption that for all $a\in\mathbb I$ it holds that $F_a$ and $\Psi_a$ are measurable;
 the fact that for all $\rho\in\hsopenclosed{0,1}$ it holds that
 $\R^{h_\rho}\ni\hsparen{y_1,\ldots,y_{h_\rho}}\mapsto\operatorname{median}\hsparen{y_1,y_2,\ldots,y_{h_\rho}}\in\R$ is continuous;
}{that for all $a=\hsparen{d,\delta,n}\in\mathbb I$, $\rho\in\hsopenclosed{0,1}$ it holds that
$f_{a,\rho}$ and $U_{d,\delta,\rho,n}$ are measurable and that for all $x\in\R^d$ it holds that
\begin{equation}\llabel{finite-representation}
 U_{d,\delta,\rho,n}\hsparen{x}
 =f_{a,\rho}\hsparen{x,\hsparen{\zeta_{a,1},\zeta_{a,2},\ldots,\zeta_{a,h_\rho N_\rho}}}\dott
\end{equation}}
\argument{
 \lref{finite-representation};
 the assumption that for all $a\in\mathbb I$, $l\in\N$ it holds that
 $\hsparen{\zeta_{a,l}}_*\hsparen{\Prob}=\operatorname{Unif}\hsparen{\hsbrackets{0,1}}$;
 the fact that for all $\rho\in\hsopenclosed{0,1}$, $m\in\N_0$ it holds that
 $\hsset{\omega\in\Omega\colon h_\rho N_\rho=m}\in\hsset{\varnothing,\Omega}$;
 the fact that for all $d\in\N$ it holds that $\R^d\ni x\mapsto0\in\R$ is measurable;
}{\cref{thm:cost:modular.finite}\dott}

In the following for every $a=\hsparen{d,\delta,n}\in\mathbb I$, $\rho\in\hsopenclosed{0,1}$ let
$\mathcal T_{d,\delta,\rho,n}\colon\R^d\times\Omega\to\mathsf{Trace}$ satisfy for all $x\in\R^d$, $\omega\in\Omega$ that
\begin{equation}\llabel{evaluation-trace}
 \mathcal T_{d,\delta,\rho,n}\hsparen{x,\omega}=
 \mathsf{record}_{Q_{a,h_\rho N_\rho}}\hsparen{\varnothing,\omega}\diamond
 \mathsf{record}_{\mathbf q_{a,\rho}}\hsparen{x,\omega}\ifnocf.
\end{equation}
\cfload[.]
\startnewargseq
\argument{
 \lref{root-cap}; \lref{evaluation-trace};
 the fact that for all $\rho\in\hsopenclosed{0,1}$ it holds that $h_\rho N_\rho\in\N$;
}{\cref{thm:cost:modular.evaluation}\dott}
\startnewargseq
\argument{
 \cref{set:cost:family.eq:cost:modular-bias}; \cref{set:cost:family.root-moments};
 \cref{thm:cost:modular.picard}; \lref{root-cap};
 the triangle inequality;
}{\cref{thm:cost:modular.error}\dott}
\startnewargseq
\argument{
 \cref{set:cost:work.work-trace}; \cref{set:cost:work.work-sequence};
 \cref{set:cost:family.root-charge}; \cref{set:cost:family.preparation};
 \lref{root-cap}; \lref{evaluation-trace};
 the assumption that for all $a=\hsparen{d,\delta,n}\in\mathbb I$ it holds that $D_{d,\delta}\ge1$ and $\Lambda_a\ge2$;
}{\cref{thm:cost:modular.work}\dott}
\startnewargseq
\argument{
 \cref{thm:cost:modular.picard};
 the assumption that for all $s\in\hsopenclosed{0,1}$ it holds that
 $\xi\hsparen{s}=2\min\hsset{k\in\N\colon\mathfrak e_{2k}\le s}$;
 the fact that for all $k\in\N$ it holds that $\Gamma\hsparen{1+k}=k!$;
 \cref{lem:cost:depth.existence} in \cref{lem:cost:depth}
 (applied with $c\curvearrowleft b_1$, $a\curvearrowleft b_2$ in the notation of \cref{lem:cost:depth});
}{that there exists $m\colon\hsopenclosed{0,1}\to\N$ which satisfies that for all $s\in\hsopenclosed{0,1}$ it holds that
$\mathfrak e_{\xi\hsparen{s}}\le s$ and
\begin{equation}\llabel{comparison-depth}
 \xi\hsparen{s}\le m\hsparen{s}=2\min\hsset{k\in\N\colon b_1b_2^{2k}\le s k!}\dott
\end{equation}}
\startnewargseq
\argument{
 \cref{thm:cost:modular.error}; \lref{comparison-depth};
 the fact that for all $\varepsilon\in\hsopenclosed{0,1}$ it holds that
 $\hsparen{2+\sqrt2}\varepsilon/8\le\varepsilon$;
}{\cref{thm:cost:modular.accuracy}\dott}
\startnewargseq
\argument{
 \lref{comparison-depth};
 the fact that for all $\alpha\in\hsclosedopen{0,\infty}$, $b\in\hsclosedopen{2,\infty}$,
 $\eta\in\hsparen{0,\infty}$, $s\in\hsopenclosed{0,1}$ it holds that
 $\hsbrackets{b\hsparen{\xi\hsparen{s}}^\alpha}^{\xi\hsparen{s}+1}
 \le\hsbrackets{b\hsparen{m\hsparen{s}}^{\alpha+\eta/8}}^{m\hsparen{s}+1}$;
 \cref{lem:cost:absorption} (applied for every $\alpha\in\hsclosedopen{0,\infty}$,
 $b\in\hsclosedopen{2,\infty}$, $\eta\in\hsparen{0,\infty}$ with
 $x\curvearrowleft b_1$, $y\curvearrowleft b_2$, $z\curvearrowleft\alpha+\eta/8$,
 $t\curvearrowleft\eta/4$, $A\curvearrowleft b$, $n\curvearrowleft m$, $K\curvearrowleft0$
 in the notation of \cref{lem:cost:absorption});
}{that for all $\alpha\in\hsclosedopen{0,\infty}$, $b\in\hsclosedopen{2,\infty}$, $\eta\in\hsparen{0,\infty}$ it holds that
\begin{equation}\llabel{depth-factor}
 \sup_{s\in\hsopenclosed{0,1}}s^{2\alpha+\eta/2}\hsbrackets{b\hsparen{\xi\hsparen{s}}^\alpha}^{\xi\hsparen{s}+1}<\infty\dott
\end{equation}}
\argument{
 \lref{depth-factor};
 the fact that for all $\eta\in\hsparen{0,\infty}$ it holds that
 $\sup_{s\in\hsopenclosed{0,1}}s^{\eta/2}\hsabs{\ln s}=2/(\mathrm e\eta)$;
}{that for all $\alpha\in\hsclosedopen{0,\infty}$, $b\in\hsclosedopen{2,\infty}$, $\eta\in\hsparen{0,\infty}$ it holds that
\begin{equation}\llabel{branch-absorption}
 \sup_{s\in\hsopenclosed{0,1}}s^{2\alpha+\eta}\hsparen{1+\hsabs{\ln s}}
 \hsbrackets{b\hsparen{\xi\hsparen{s}}^\alpha}^{\xi\hsparen{s}+1}<\infty\dott
\end{equation}}
\argument{
  \lref{branch-absorption};
 the assumption that for all $d,n\in\N$, $\delta\in\hsopenclosed{0,1}$ it holds that $\Lambda_{\hsparen{d,\delta,n}}\le b n^\alpha$;
 the fact that for all $\varepsilon\in\hsopenclosed{0,1}$, $z\in\hsparen{0,\infty}$ it holds that
 $\hsparen{\varepsilon/8}^{-z}=8^z\varepsilon^{-z}$;\cref{thm:cost:modular.work};
}{\cref{thm:cost:modular.polynomial}\dott}
\end{aproof}

\begin{athm}{lemma}{lem:cost:root-moments}
Assume \cref{set:rec:scheme}, let $\varrho,\lambda\in\hsparen{0,\infty}$,
$M\in\hsbrackets{1,A_2}$ satisfy $\varrho=\pi A_1\hsparen{T/2}^{1/2}$,
$\lambda=\max\hsset{1,16\pi^2\hsparen{A_1}^2,1024\pi^4\hsparen{A_1}^4T}$, and
\begin{equation}\llabel{budget}
 \hsparen{M=4\hsparen{A_0+1}\exp\hsparen{\lambda T}}
 \lor\hsparen{2\hsparen{1-\varrho}M=2A_0+\pi A_1T},
\end{equation}
and let $\mathfrak X\colon\R^d\times\Omega\to\R$ satisfy for all $x\in\R^d$ that
$\mathfrak X\hsparen{x}=\coord{Y_n^{\hsparen{0}}\hsparen{T,x}}{1}$ \cfload.
Then
\begin{enumerate}[label=(\roman*)]
\item\llabel{measurable} it holds that $\mathfrak X$ is measurable and
\item\llabel{moments} it holds for all $x\in\R^d$ that
$\E\hsbrackets{\mathfrak X\hsparen{x}}=v_n\hsparen{T,x}$ and
$\LpNorm{\mathfrak X\hsparen{x}}_{L^{2-\theta}\hsparen{\Prob;\R}}\le M$.
\end{enumerate}
\cfout
\end{athm}
\begin{aproof}
We claim that for all $j\in\hsset{0,1,\ldots,n}$, $\eta\in\Theta$, $D\in\mathcal B\hsparen{\R^{d+1}}$,
$t\in\hsbrackets{0,T}$, $x,e\in\R^d$ it holds that
$\hsparen{Y_j^\eta}^{-1}\hsparen{D}\in\mathcal B\hsparen{\hsbrackets{0,T}\times\R^d}\otimes\mathcal S$,
$\LpNorm{Y_j^\eta\hsparen{t,x}}_{L^{2-\theta j/n}\hsparen{\Prob;\R^{d+1}}}\le M$, and
\begin{equation}\llabel{address-bounds}
 \LpNorm{Z_j^\eta\hsparen{t,x,e}}_{L^{2-\theta j/n}\hsparen{\Prob;\R^{d+1}}}\le M\hsabs{e}.
\end{equation}
In our proof of \lref{address-bounds} we distinguish between the case $M=4\hsparen{A_0+1}\exp\hsparen{\lambda T}$
and the case $2\hsparen{1-\varrho}M=2A_0+\pi A_1T$ (cf.\ \lref{budget}).
We first prove \lref{address-bounds} in the case
\begin{equation}\llabel{global-case}
 M=4\hsparen{A_0+1}\exp\hsparen{\lambda T}.
\end{equation}
In the following let
$\mathcal W=\hsparen{\mathcal W_m^\eta}_{\hsparen{m,\eta}\in\hsset{0,1,\ldots,n}\times\Theta}
\colon\hsset{0,1,\ldots,n}\times\Theta
\to\hsparen{\N_0\cup\hsset{\infty}}^{\hsbrackets{0,T}\times\R^d\times\R^d\times\Omega}$
satisfy for all $m\in\hsset{1,2,\ldots,n}$, $\eta\in\Theta$,
$t,s\in\hsbrackets{0,T}$, $x,y,z\in\R^d$, $\omega\in\Omega$,
$\rho=\hsparen{\rho_1,\rho_2,\ldots}\in\hsparen{\N_0}^{\N}$, $\ell\in\N_0\cup\hsset{\infty}$
with $s=tV^\eta\hsparen{\omega}$, $z=X^\eta\hsparen{t,x,\omega}$,
$\rho=\mathsf{Query}_m\hsparen{s,z,y,\boldsymbol{\xi}^{\hsparen{\eta,1}}\hsparen{\omega}}$,
and $\ell=\mathsf{Len}_m^\eta\hsparen{s,z,y,\omega}$ that $\mathcal W_0^\eta=0$ and
\begin{equation}\llabel{work-at-depth}
\begin{aligned}
 &\mathcal W_m^\eta\hsparen{t,x,y,\omega}\\
 &\quad=\begin{cases}
  \mathsf C_m^\eta\hsparen{t,x,y,\hsparen{0,0,\ldots},\omega}
   &\colon\hsparen{t=0}\lor\hsparen{m=\chi}\\
  \begin{aligned}
   &\mathcal W_{m-1}^{\hsparen{\eta,2}}\hsparen{s,z,\mathfrak B_{m-1}^\eta\hsparen{t,x,\omega},\omega}\\
   &+\mathsf C_m^\eta\hsparen[\big]{t,x,y,
     \hsparen[\big]{Y_{m-1}^{\hsparen{\eta,1,0,1}}\hsparen{s,z,\omega},
     Y_{m-1}^{\hsparen{\eta,1,0,2}}\hsparen{s,z,\omega},\ldots},\omega}\\
   &+\sum_{r=1}^{\ell}\mathcal W_{m-1}^{\hsparen{\eta,1,0,\rho_r}}\hsparen{s,z,0,\omega}
  \end{aligned}
   &\colon\begin{gathered}
    \hsparen{t>0}\land\hsparen{m>\chi}\\
    {}\land\hsparen{\ell<\infty}
   \end{gathered}\\
  \infty&\colon\begin{gathered}
    \hsparen{t>0}\land\hsparen{m>\chi}\\
    {}\land\hsparen{\ell=\infty}\ifnocf.
   \end{gathered}
 \end{cases}
\end{aligned}
\end{equation}
\cfload[.]
\startnewargseq
\argument{
 \lref{budget};
 the assumption that $A_1\ge1$;
 the assumption that $T>0$;
}{that \llabel{weight-factors}$\lambda\ge1$,
$\pi A_1\lambda^{-1/2}\le1/4$, and
$\pi A_1\hsparen{T/\lambda}^{1/4}\le1/\hsparen{4\sqrt2}$\dott}
\argument{
 \lref{weight-factors};
 the assumption that $A_0\ge1$;
 the fact that $\sqrt3\le2\le\mathrm e$;
}{that
$A_0+\pi A_1\hsparen{2\mathrm e\lambda}^{-1}
 +4\pi A_1\hsparen{A_0+1}\hsparen{2\mathrm e\lambda}^{-1/2}\le2\hsparen{A_0+1}$
and
\begin{equation}\llabel{global-calibration}
 \frac{A_0}{\sqrt2}+\frac{\pi A_1}{\sqrt2\,\mathrm e\lambda}
 +\frac{4\sqrt3\,\pi A_1\hsparen{A_0+1}T^{1/4}}{\sqrt2\,\lambda^{1/4}}
 \le2\hsparen{A_0+1}\le4\hsparen{A_0+1}\dott
\end{equation}}
\argument{
 \cref{set:rec:modules.eq:rec:sampler-interface};
 \cref{set:rec:modules.eq:conditionalsampler};
 \cref{set:rec:scheme.coefficient-seed-realization};
 \lref{global-case};
 \lref{work-at-depth};
 \lref{global-calibration};
 the assumption that $\chi\in\hsset{0,1}$;
 the assumption that $1\le M\le A_2$;
 \cref{prop:rec:moments.existence,prop:rec:moments.moments} in \cref{prop:rec:moments}
 (applied for every $j\in\hsset{0,1,\ldots,n}$, $\eta\in\Theta$ with
 $\mathfrak M\curvearrowleft4\hsparen{A_0+1}$, $\lambda\curvearrowleft\lambda$,
 $\hsparen{\mathsf W_m^\vartheta}_{\hsparen{m,\vartheta}\in\hsset{0,1,\ldots,n}\times\Theta}
 \curvearrowleft\hsparen{\mathcal W_m^\vartheta}_{\hsparen{m,\vartheta}\in\hsset{0,1,\ldots,n}\times\Theta}$,
 $A_2\curvearrowleft M$, $j\curvearrowleft j$, $\vartheta\curvearrowleft\eta$
 in the notation of \cref{prop:rec:moments});
}{\lref{address-bounds}\dott}
This proves \lref{address-bounds} in the case $M=4\hsparen{A_0+1}\exp\hsparen{\lambda T}$.
We now prove \lref{address-bounds} in the case
\begin{equation}\llabel{short-case}
 2\hsparen{1-\varrho}M=2A_0+\pi A_1T.
\end{equation}
\startnewargseq
\argument{
 \lref{short-case};
 the assumption that $A_0,A_1\in\hsclosedopen{1,\infty}$;
 the assumption that $M\in\hsbrackets{1,A_2}$;
 the assumption that $T\in\hsparen{0,\infty}$;
}{that \llabel{short-budget}$\varrho<1$ and
$M=\hsparen{2A_0+\pi A_1T}/\hsparen{2\hsparen{1-\varrho}}$\dott}
\argument{
 \cref{set:rec:modules.eq:rec:sampler-interface};
 \cref{set:rec:modules.eq:conditionalsampler};
 \cref{set:rec:scheme.coefficient-seed-realization};
 \lref{short-budget};
 the assumption that $M\le A_2$;
 \cref{prop:rec:short-moments.measurable,prop:rec:short-moments.moments} in \cref{prop:rec:short-moments}
 (applied for every $j\in\hsset{0,1,\ldots,n}$, $e\in\R^d$ with
 $A_2\curvearrowleft M$, $\varrho\curvearrowleft\varrho$, $j\curvearrowleft j$, $e\curvearrowleft e$
 in the notation of \cref{prop:rec:short-moments});
}{\lref{address-bounds}\dott}
This proves \lref{address-bounds} in the case $2\hsparen{1-\varrho}M=2A_0+\pi A_1T$.
This completes the proof of \lref{address-bounds}.

\startnewargseq
\argument{
 \lref{address-bounds};
 the assumption that for all $x\in\R^d$ it holds that
 $\mathfrak X\hsparen{x}=\coord{Y_n^{\hsparen{0}}\hsparen{T,x}}{1}$;
 the fact that $\R^{d+1}\ni z\mapsto\coord{z}{1}\in\R$ is continuous;
}{\cref{lem:cost:root-moments.measurable}\dott}
\startnewargseq
\argument{
 \cref{set:rec:data.eq:rec:picard};
 \lref{address-bounds};
 the assumption that $M\le A_2$;
 \cref{thm:rec:compatibility} (applied with $j\curvearrowleft n$, $\vartheta\curvearrowleft\hsparen{0}$
 in the notation of \cref{thm:rec:compatibility});
 the assumption that for all $x\in\R^d$ it holds that
 $\mathfrak X\hsparen{x}=\coord{Y_n^{\hsparen{0}}\hsparen{T,x}}{1}$;
 the fact that for all $z\in\R^{d+1}$ it holds that $\hsabs{\coord{z}{1}}\le\hsabs{z}$;
}{\cref{lem:cost:root-moments.moments}\dott}
\end{aproof}

\begin{athm}{lemma}{lem:cost:root-work}
Let $\hsparen{\Omega,\mathcal S,\Prob}$ be a probability space, let $d,n\in\N$,
$T\in\hsparen{0,\infty}$, $D\in\hsclosedopen{1,\infty}$, $b\in\hsclosedopen{2,\infty}$,
$w\in\hsbrackets{0,Db}$, $E=\hsbrackets{0,T}\times\R^d\times\R^d$,
$\Theta=\bigcup_{m=1}^\infty\hsparen{\N_0}^m$, $I=\Theta\times\hsset{1,2}$,
for every $\eta\in\Theta$ let $\mathcal F^\eta\subseteq\mathcal S$ be a sigma-algebra,
let $\mathcal T\colon\Omega\to\hsparen{\hsparen{\Theta\cup\hsset{\varnothing}}\times\hsclosedopen{0,\infty}}^\N$
satisfy for all $B\in\hsparen{\mathcal P\hsparen{\Theta\cup\hsset{\varnothing}}
\otimes\mathcal B\hsparen{\hsclosedopen{0,\infty}}}^{\otimes\N}$ that $\mathcal T^{-1}\hsparen{B}\in\mathcal S$,
let $\mathsf{Plan}\colon E\times\Omega\to
\hsparen{\hsparen{\Theta\cup\hsset{\varnothing}}\times\hsclosedopen{0,\infty}}^\N$
satisfy for all $t\in\hsopenclosed{0,T}$, $x,e\in\R^d$ that
\begin{equation}\llabel{schedule-representation}
 \mathsf{Plan}\hsparen{t,x,e}=\mathcal T,
\end{equation}
for every $j\in\N_0$, $a=\hsparen{\eta,i}\in I$ let
$\mathfrak W_{j,a}\colon E\times\Omega\to\hsbrackets{0,\infty}$ be
$\hsparen{\mathcal B\hsparen{E}\otimes\mathcal F^\eta}$-measurable,
let $c_j\in\hsbrackets{0,\infty}$, $j\in\N_0$, satisfy for all $j\in\N_0$ that
\begin{equation}\llabel{expected-charge}
 c_j=\sup_{a\in I,\,u\in E}\E\hsbrackets{\mathfrak W_{j,a}\hsparen{u}},
\end{equation}
assume for all $a\in I$, $u\in E$ that $\mathfrak W_{0,a}\hsparen{u}\le D$,
for every $j,k\in\N$, $a,\beta\in I$, $u\in E$
let $J_{j,a,\beta,k,u}\in\mathcal S$ and let $U_{j,a,\beta,k,u}\colon\Omega\to E$ be measurable,
assume for all $j\in\hsset{1,2,\ldots,n}$, $a,\beta=\hsparen{\eta,i}\in I$, $k\in\N$, $u\in E$
that $\sigma\hsparen{\mathbf1_{J_{j,a,\beta,k,u}},U_{j,a,\beta,k,u}}$ and $\mathcal F^\eta$ are independent,
for every $j\in\N$, $a\in I$, $u\in E$ let
$\mathfrak L_{j,a,u}\colon\Omega\to\hsbrackets{0,\infty}$ be measurable,
assume for all $j\in\hsset{1,2,\ldots,n}$, $a\in I$, $u\in E$ that
\begin{equation}\llabel{mean-charges}
 \E\hsbrackets{\mathfrak L_{j,a,u}}\le w
 \qquad\text{and}\qquad
 \sum_{\beta\in I}\sum_{k=1}^{\infty}\Prob\hsparen{J_{j,a,\beta,k,u}}\le b,
\end{equation}
assume for all $j\in\hsset{1,2,\ldots,n}$, $a\in I$, $u\in E$, $\omega\in\Omega$ that
\begin{equation}\llabel{charge-decomposition}
 \mathfrak W_{j,a}\hsparen{u,\omega}\le \mathfrak L_{j,a,u}\hsparen{\omega}
 +\sum_{\beta\in I}\sum_{k\in\hsset{l\in\N\colon\omega\in J_{j,a,\beta,l,u}}}
 \mathfrak W_{j-1,\beta}\hsparen{U_{j,a,\beta,k,u}\hsparen{\omega},\omega},
\end{equation}
and assume
\begin{equation}\llabel{terminal-charge}
 \sum_{k=1}^\infty\coord{\coord{\mathsf{Plan}\hsparen{T,0,0}}{k}}{2}
 \le \mathfrak W_{n,\hsparen{\hsparen{0},1}}\hsparen{T,0,0}\ifnocf.
\end{equation}
\cfload[.]
Then
\begin{enumerate}[label=(\roman*)]
\item\llabel{levels} it holds for all $j\in\hsset{1,2,\ldots,n}$ that $c_0\le D$ and $c_j\le w+bc_{j-1}$,
\item\llabel{schedule} it holds for all $t\in\hsopenclosed{0,T}$, $x,e\in\R^d$ that
$\mathsf{Plan}\hsparen{t,x,e}=\mathsf{Plan}\hsparen{T,0,0}$, and
\item\llabel{expectation} it holds that
$\E\hsbrackets{\sum_{k=1}^\infty\coord{\coord{\mathsf{Plan}\hsparen{T,0,0}}{k}}{2}}
\le c_n\le 3Db^{n+1}$.
\end{enumerate}
\cfout
\end{athm}
\begin{aproof}
\argument{
 \lref{expected-charge};
 the assumption that for all $j\in\N_0$, $\beta=\hsparen{\eta,i}\in I$
 it holds that $\mathfrak W_{j,\beta}$ is $\hsparen{\mathcal B\hsparen{E}\otimes\mathcal F^\eta}$-measurable;
 the assumption that for all $j,k\in\N$, $a,\beta\in I$, $u\in E$ it holds that
 $J_{j,a,\beta,k,u}\in\mathcal S$ and that $U_{j,a,\beta,k,u}$ is measurable;
 the assumption that for all $j\in\hsset{1,2,\ldots,n}$, $a,\beta=\hsparen{\eta,i}\in I$, $k\in\N$, $u\in E$
 it holds that $\sigma\hsparen{\mathbf1_{J_{j,a,\beta,k,u}},U_{j,a,\beta,k,u}}$ and $\mathcal F^\eta$ are independent;
 Dynkin's $\pi$-$\lambda$ theorem;
 Tonelli's theorem;
}{that for all $j\in\hsset{1,2,\ldots,n}$, $a,\beta\in I$, $k\in\N$, $u\in E$ with $c_{j-1}<\infty$ it holds that
\begin{equation}\llabel{one-request}
 \begin{split}
 &\int_{J_{j,a,\beta,k,u}}\mathfrak W_{j-1,\beta}\hsparen{U_{j,a,\beta,k,u}\hsparen{\omega},\omega}
 \,\Prob\hsparen{\dd\omega}\\
 &\quad=\int_{J_{j,a,\beta,k,u}}\int_\Omega
 \mathfrak W_{j-1,\beta}\hsparen{U_{j,a,\beta,k,u}\hsparen{\omega_1},\omega_2}
 \,\Prob\hsparen{\dd\omega_2}\,\Prob\hsparen{\dd\omega_1}
 \le c_{j-1}\Prob\hsparen{J_{j,a,\beta,k,u}}\dott
 \end{split}
\end{equation}}
\startnewargseq
\argument{
 \lref{expected-charge};
 \lref{mean-charges};
 \lref{charge-decomposition};
 \lref{one-request};
 Tonelli's theorem;
}{that for all $j\in\hsset{1,2,\ldots,n}$ with $c_{j-1}<\infty$ it holds that
\begin{equation}\llabel{mean-recursion}
 \begin{split}
 c_j&\le\sup_{a\in I,\,u\in E}\hsbrackets[\bigg]{\E\hsbrackets{\mathfrak L_{j,a,u}}
 +\sum_{\beta\in I}\sum_{k=1}^\infty\int_{J_{j,a,\beta,k,u}}
 \mathfrak W_{j-1,\beta}\hsparen{U_{j,a,\beta,k,u}\hsparen{\omega},\omega}\,\Prob\hsparen{\dd\omega}}\\
 &\le\sup_{a\in I,\,u\in E}\hsbrackets[\bigg]{\E\hsbrackets{\mathfrak L_{j,a,u}}
 +c_{j-1}\sum_{\beta\in I}\sum_{k=1}^\infty\Prob\hsparen{J_{j,a,\beta,k,u}}}
 \le w+bc_{j-1}<\infty\dott
 \end{split}
\end{equation}}
We claim that for all $j\in\hsset{0,1,\ldots,n}$ it holds that
\begin{equation}\llabel{iterated-bound}
 c_j+2D\le3Db^j.
\end{equation}
We now prove \lref{iterated-bound} by induction on $j\in\hsset{0,1,\ldots,n}$.
For the base case $j=0$:
\startnewargseq
\argument{
 \lref{expected-charge};
 the assumption that for all $a\in I$, $u\in E$ it holds that $\mathfrak W_{0,a}\hsparen{u}\le D$;
}{that
\begin{equation}\llabel{induction-base}
 c_0+2D\le D+2D=3D\dott
\end{equation}}
This proves \lref{iterated-bound} in the base case $j=0$.
For the induction step we assume that there exists $\ell\in\hsset{0,1,\ldots,n-1}$ which satisfies that
\begin{equation}\llabel{induction-hypothesis}
 c_\ell+2D\le3Db^\ell<\infty.
\end{equation}
\startnewargseq
\argument{
 \lref{mean-recursion};
 \lref{induction-hypothesis};
 the assumption that $w\le Db$;
 the assumption that $b\ge2$;
}{that
\begin{equation}\llabel{induction-step}
 c_{\ell+1}+2D\le w+bc_\ell+2D\le b\hsparen{c_\ell+2D}\le3Db^{\ell+1}\dott
\end{equation}}
\startnewargseq
\argument{
 \lref{induction-base};
 \lref{induction-step};
 induction;
}{\lref{iterated-bound}\dott}
\startnewargseq
\argument{
 \lref{mean-recursion};
 \lref{iterated-bound};
}{\cref{lem:cost:root-work.levels}\dott}
\startnewargseq
\argument{
 \lref{schedule-representation};
 the assumption that $T>0$;
}{\cref{lem:cost:root-work.schedule}\dott}
\startnewargseq
\argument{
 \lref{schedule-representation};
 \lref{expected-charge};
 \lref{terminal-charge};
 \lref{iterated-bound};
 the assumption that $\mathcal T$ is measurable;
 the fact that $\hsparen{\hsparen{0},1}\in I$;
 the fact that $\hsparen{T,0,0}\in E$;
 the fact that $b^n\le b^{n+1}$;
}{\cref{lem:cost:root-work.expectation}\dott}
\end{aproof}

\begin{athm}{corollary}{cor:cost:modules-modulus}
Assume \cref{set:cost:family} and let $b\in\hsclosedopen{2,\infty}$ satisfy for all
$d,n\in\N$, $\delta\in\hsopenclosed{0,1}$ that
\begin{equation}\llabel{branch-bound}
 \Lambda_{\hsparen{d,\delta,n}}\le bn^{\hsparen{2-\theta}/\hsparen{1-\theta}}\ifnocf.
\end{equation}
\cfload[.]
Then there exist measurable $U_{d,\varepsilon}\colon\R^d\times\Omega\to\R$,
$\hsparen{d,\varepsilon}\in\N\times\hsopenclosed{0,1}$, and
$\mathcal T_{d,\varepsilon}\colon\R^d\times\Omega\to\mathsf{Trace}\backslash\hsset{\infty}$,
$\hsparen{d,\varepsilon}\in\N\times\hsopenclosed{0,1}$, such that
\begin{enumerate}[label=(\roman*)]
\item\llabel{accuracy} it holds for all $d\in\N$, $\varepsilon\in\hsopenclosed{0,1}$ that
$U_{d,\varepsilon}$ has a \finiteseed\ and that
$\sup_{x\in\R^d}\LpNorm{U_{d,\varepsilon}\hsparen{x}-u_d\hsparen{T,x}}_{L^2\hsparen{\Prob;\R}}\le\varepsilon$,
\item\llabel{evaluation} for all $d\in\N$, $\varepsilon\in\hsopenclosed{0,1}$ there exist
$n,l\in\N$, $q\in\mathsf{Procedure}$ with $\mathsf{Input}_q=\R^d$, $\mathsf{Seed}_q=\Omega$,
and $\mathsf{Data}_q=\mathsf{Data}_{R_{\hsparen{d,\varepsilon/8,n},1}}$ such that for all
$x\in\R^d$ it holds that
\begin{equation}\llabel{evaluation-trace}
 \mathsf{Result}_q\hsparen{x}=\hsparen{U_{d,\varepsilon}\hsparen{x}}
 \qquad\text{and}\qquad
 \mathcal T_{d,\varepsilon}\hsparen{x}
 =\mathsf{record}_{Q_{\hsparen{d,\varepsilon/8,n},l}}\hsparen{\varnothing}
 \diamond\mathsf{record}_q\hsparen{x},
\end{equation}
\item\llabel{fixed} for all $\eta\in\hsparen{0,\infty}$ there exists $c\in\hsparen{0,\infty}$
such that for all $d\in\N$, $\varepsilon\in\hsopenclosed{0,1}$ it holds that
\begin{equation}\llabel{eq:cost:modules-modulus-work}
 \sup_{x\in\R^d,\,\omega\in\Omega}\work\hsparen{\mathcal T_{d,\varepsilon}\hsparen{x,\omega}}
 \le P_{d,\varepsilon/8}+cD_{d,\varepsilon/8}\varepsilon^{-\hsparen{3\hsparen{2-\theta}/\hsparen{1-\theta}+\eta}},
\end{equation}
and
\item\llabel{optimized} for all $\eta\in\hsparen{3\theta/\hsparen{1-\theta},\infty}$
there exists $c\in\hsparen{0,\infty}$ such that for all $d\in\N$, $\varepsilon\in\hsopenclosed{0,1}$ it holds that
\begin{equation}\llabel{eq:cost:modules-optimized}
 \sup_{x\in\R^d,\,\omega\in\Omega}\work\hsparen{\mathcal T_{d,\varepsilon}\hsparen{x,\omega}}
 \le P_{d,\varepsilon/8}+cD_{d,\varepsilon/8}\varepsilon^{-\hsparen{6+\eta}}.
\end{equation}
\end{enumerate}
\cfout
\end{athm}
\begin{aproof}
\argument{
 \cref{set:cost:family.terminal-picard-bound};
 the fact that for all $k\in\N$, $j\in\hsset{0,1,\ldots,2k-1}$ it holds that
 $\Gamma\hsparen{1+2k-j/2}\ge k!$;
 the fact that for all $k\in\N$ it holds that
 $\sum_{j=0}^{2k-1}\binom{2k-1}{j}T^{2k-j/2}=T\hsparen{T+\sqrt T}^{2k-1}$;
 the fact that for all $r\in\R$ it holds that $\limsup_{k\to\infty}r^{2k}/k!=0$;
}{that for all $s\in\hsopenclosed{0,1}$ it holds that
\begin{equation}\llabel{admissible-depths}
 \hsset{k\in\N\colon\mathfrak e_{2k}\le s}\ne\varnothing\dott
\end{equation}}
\argument{
 \lref{admissible-depths};
}{that there exists $\xi\colon\hsopenclosed{0,1}\to\N$ which satisfies that
for all $s\in\hsopenclosed{0,1}$ it holds that
\begin{equation}\llabel{depth}
 \xi\hsparen{s}=2\min\hsset{k\in\N\colon\mathfrak e_{2k}\le s}\dott
\end{equation}}
\startnewargseq
\argument{
 \lref{branch-bound};
 \lref{depth};
 the assumption that $\theta\in\hsparen{0,1}$ and $M\ge1$;
 \cref{thm:cost:modular.finite,thm:cost:modular.evaluation,thm:cost:modular.accuracy,thm:cost:modular.polynomial} in \cref{thm:cost:modular}
 (applied with $\xi\curvearrowleft\xi$,
 $b_0\curvearrowleft3\hsparen{10^{6(2-\theta)/(1-\theta)+24}}M^{(2-\theta)/(1-\theta)}\hsparen{1+\ln M}$,
 $\alpha\curvearrowleft\hsparen{2-\theta}/\hsparen{1-\theta}$,
 $b\curvearrowleft b$ in the notation of \cref{thm:cost:modular});
}{that there exist measurable $U_{d,\varepsilon}\colon\R^d\times\Omega\to\R$,
$\hsparen{d,\varepsilon}\in\N\times\hsopenclosed{0,1}$, and
$\mathcal T_{d,\varepsilon}\colon\R^d\times\Omega\to\mathsf{Trace}\backslash\hsset{\infty}$,
$\hsparen{d,\varepsilon}\in\N\times\hsopenclosed{0,1}$, which satisfy that
\begin{enumerate}[label=\Roman*)]
\item\llabel{selected-accuracy} it holds for all $d\in\N$, $\varepsilon\in\hsopenclosed{0,1}$ that
$U_{d,\varepsilon}$ has a \finiteseed\ and that
\begin{equation}\llabel{selected-error}
 \sup_{x\in\R^d}\LpNorm{U_{d,\varepsilon}\hsparen{x}-u_d\hsparen{T,x}}_{L^2\hsparen{\Prob;\R}}\le\varepsilon,
\end{equation}
\item\llabel{selected-procedure} for all $d\in\N$, $\varepsilon\in\hsopenclosed{0,1}$ there exist $n,l\in\N$, $q\in\mathsf{Procedure}$
with $\mathsf{Input}_q=\R^d$, $\mathsf{Seed}_q=\Omega$, and
$\mathsf{Data}_q=\mathsf{Data}_{R_{\hsparen{d,\varepsilon/8,n},1}}$ such that for all $x\in\R^d$ it holds that
\begin{equation}\llabel{selected-evaluation}
 \mathsf{Result}_q\hsparen{x}=\hsparen{U_{d,\varepsilon}\hsparen{x}}
 \qquad\text{and}\qquad
 \mathcal T_{d,\varepsilon}\hsparen{x}
 =\mathsf{record}_{Q_{\hsparen{d,\varepsilon/8,n},l}}\hsparen{\varnothing}
 \diamond\mathsf{record}_q\hsparen{x},
\end{equation}
and
\item\llabel{selected-charge} for all $\eta\in\hsparen{0,\infty}$ there exists $c\in\hsparen{0,\infty}$ such that
for all $d\in\N$, $\varepsilon\in\hsopenclosed{0,1}$ it holds that
\begin{equation}\llabel{selected-work}
 \sup_{x\in\R^d,\,\omega\in\Omega}\work\hsparen{\mathcal T_{d,\varepsilon}\hsparen{x,\omega}}
 \le P_{d,\varepsilon/8}+cD_{d,\varepsilon/8}\varepsilon^{-\hsparen{3\hsparen{2-\theta}/\hsparen{1-\theta}+\eta}}\dott
\end{equation}
\end{enumerate}}
\startnewargseq
\argument{
 \cref{cor:cost:modules-modulus.selected-accuracy,cor:cost:modules-modulus.selected-procedure,cor:cost:modules-modulus.selected-charge};
 the assumption that $\theta\in\hsparen{0,1}$;
 the fact that for all $\eta\in\hsparen{3\theta/\hsparen{1-\theta},\infty}$ it holds that
 $\eta-3\theta/\hsparen{1-\theta}>0$ and
 $3\hsparen{2-\theta}/\hsparen{1-\theta}+\hsparen{\eta-3\theta/\hsparen{1-\theta}}=6+\eta$;
}{\cref{cor:cost:modules-modulus.accuracy,cor:cost:modules-modulus.evaluation,cor:cost:modules-modulus.fixed,cor:cost:modules-modulus.optimized}\dott}
\end{aproof}

\begin{athm}{corollary}{cor:cost:derivatives}
Assume \cref{set:cost:family}, let $c_0,c_1\in\hsclosedopen{1,\infty}$,
let $\nu_\ell\in\N\cap\hsbrackets{2^\ell,2^{\ell+1}}$, $\ell\in\N_0$,
for every $n\in\N$ let $m_n\in\N\cap\hsbrackets{1,c_0n^{1/(1-\theta)}}$,
$q_n\in\hsopenclosed{0,1/2-\theta/(32n)}$,
let $\alpha\colon\Theta\times\N\to\Theta$ satisfy for all $\vartheta\in\Theta$, $k\in\N$ that
\begin{equation}\llabel{child-addresses}
 \alpha\hsparen{\vartheta,1}=\vartheta\mathbin{\tupleconcat}\hsparen{2}
 \qquad\text{and}\qquad
 \alpha\hsparen{\vartheta,k+1}=\vartheta\mathbin{\tupleconcat}\hsparen{1,0,k},
\end{equation}
for every $a\in\mathbb I$ let
$J_{a,i}^\vartheta\colon\Omega\to\N_0$, $\hsparen{\vartheta,i}\in\Theta\times\N$, be \iid\ \RVs,
assume for all $a=\hsparen{d,\delta,n}\in\mathbb I$, $\ell\in\N_0$ that
\begin{equation}\llabel{level-law}
 \Prob\hsparen{J_{a,1}^{\hsparen{0}}=\ell}=\hsparen{1-q_n}\hsparen{q_n}^\ell,
\end{equation}
for every $a=\hsparen{d,\delta,n}\in\mathbb I$, $\vartheta\in\Theta$ let
$\mathsf N_a^\vartheta\colon\Omega\to\N$ and $\mathsf B_a^\vartheta\colon\Omega\to\N$ satisfy
\begin{equation}\llabel{local-blocks}
 \mathsf N_a^\vartheta=1+\sum_{i=1}^{m_n}\nu_{J_{a,i}^\vartheta}
 \qquad\text{and}\qquad
 \mathsf B_a^\vartheta=32+\sum_{i=1}^{m_n}\hsbrackets[\Big]{32\hsparen{J_{a,i}^\vartheta+1}
 +8\hsparen{2^{J_{a,i}^\vartheta}+1+2J_{a,i}^\vartheta}},
\end{equation}
for every $a\in\mathbb I$, $\vartheta\in\Theta$, $j\in\N_0$ let
$W_{a,j}^\vartheta\colon\Omega\to\hsclosedopen{0,\infty}$ be a function,
assume for all $a=\hsparen{d,\delta,n}\in\mathbb I$, $\vartheta\in\Theta$, $j\in\hsset{1,2,\ldots,n}$ that
$W_{a,0}^\vartheta=D_{d,\delta}$ and
\begin{equation}\llabel{block-recurrence}
 W_{a,j}^\vartheta=c_1D_{d,\delta}\mathsf B_a^\vartheta
 +\sum_{k=1}^{\mathsf N_a^\vartheta}W_{a,j-1}^{\alpha\hsparen{\vartheta,k}},
\end{equation}
and assume for all $a=\hsparen{d,\delta,n}\in\mathbb I$ that $K_a\le W_{a,n}^{\hsparen{0}}$ \cfload[.]
Then there exist $b\in\hsclosedopen{2,\infty}$,
measurable $U_{d,\varepsilon}\colon\R^d\times\Omega\to\R$,
$\hsparen{d,\varepsilon}\in\N\times\hsopenclosed{0,1}$, and
$\mathcal T_{d,\varepsilon}\colon\R^d\times\Omega\to\mathsf{Trace}\backslash\hsset{\infty}$,
$\hsparen{d,\varepsilon}\in\N\times\hsopenclosed{0,1}$, such that
\begin{enumerate}[label=(\roman*)]
\item\llabel{counts} it holds for all $a=\hsparen{d,\delta,n}\in\mathbb I$, $\vartheta\in\Theta$,
$j\in\hsset{0,1,\ldots,n}$ that
$\max\hsset{\E\hsbrackets{\mathsf N_a^\vartheta},c_1\E\hsbrackets{\mathsf B_a^\vartheta}}\le bn^{(2-\theta)/(1-\theta)}$ and
$\E\hsbrackets{W_{a,j}^\vartheta}\le3D_{d,\delta}\hsparen{bn^{(2-\theta)/(1-\theta)}}^{j}$,
\item\llabel{finite} it holds for all $d\in\N$, $\varepsilon\in\hsopenclosed{0,1}$ that
$U_{d,\varepsilon}$ has a \finiteseed,
\item\llabel{accuracy} it holds for all $d\in\N$, $\varepsilon\in\hsopenclosed{0,1}$ that
$\sup_{x\in\R^d}\LpNorm{U_{d,\varepsilon}\hsparen{x}-u_d\hsparen{T,x}}_{L^2\hsparen{\Prob;\R}}\le\varepsilon$,
\item\llabel{evaluation} for all $d\in\N$, $\varepsilon\in\hsopenclosed{0,1}$ there exist
$n,l\in\N$, $\mathbf p\in\mathsf{Procedure}$ with $\mathsf{Input}_{\mathbf p}=\R^d$, $\mathsf{Seed}_{\mathbf p}=\Omega$,
and $\mathsf{Data}_{\mathbf p}=\mathsf{Data}_{R_{\hsparen{d,\varepsilon/8,n},1}}$ such that for all $x\in\R^d$ it holds that
$\mathsf{Result}_{\mathbf p}\hsparen{x}=\hsparen{U_{d,\varepsilon}\hsparen{x}}$ and
$\mathcal T_{d,\varepsilon}\hsparen{x}
=\mathsf{record}_{Q_{\hsparen{d,\varepsilon/8,n},l}}\hsparen{\varnothing}
\diamond\mathsf{record}_{\mathbf p}\hsparen{x}$,
and
\item\llabel{work} for all $\beta\in\hsparen{3(2-\theta)/(1-\theta),\infty}$ there exists $c_2\in\hsparen{0,\infty}$
such that for all $d\in\N$, $\varepsilon\in\hsopenclosed{0,1}$ it holds that
$\sup_{x\in\R^d,\,\omega\in\Omega}\work\hsparen{\mathcal T_{d,\varepsilon}\hsparen{x,\omega}}
\le P_{d,\varepsilon/8}+c_2D_{d,\varepsilon/8}\varepsilon^{-\beta}$\ifnocf.
\end{enumerate}
\cfout[.]
\end{athm}
\begin{aproof}
Throughout this proof let $b\in\R$ satisfy $b=64c_1\hsparen{1+16c_0/\theta}$ and for every $\vartheta\in\Theta$ let
$\mathfrak D_\vartheta\subseteq\Theta$ satisfy
$\mathfrak D_\vartheta=\hsset{\vartheta}\cup\hsset{\vartheta\mathbin{\tupleconcat}\eta\colon\eta\in\Theta}$ \cfload[.]
\startnewargseq
\argument{
 \lref{level-law}; \lref{local-blocks};
 the assumption that for all $n\in\N$ it holds that $m_n\le c_0n^{1/(1-\theta)}$ and $1-2q_n\ge\theta/(16n)$;
 the assumption that $c_1\ge1$;
 the assumption that for all $\ell\in\N_0$ it holds that $\nu_\ell\le2^{\ell+1}$;
 the assumption that for all $a\in\mathbb I$ it holds that $J_{a,i}^\vartheta$, $\hsparen{\vartheta,i}\in\Theta\times\N$, are \iid;
 the fact that for all $\ell\in\N_0$ it holds that $\ell+1\le2^\ell$ and $1+2\ell\le2^{\ell+1}$;
}{that for all $a=\hsparen{d,\delta,n}\in\mathbb I$, $\vartheta\in\Theta$ it holds that
\begin{equation}\llabel{level-moment}
 \E\hsbrackets{2^{J_{a,1}^\vartheta}}
 =\sum_{\ell=0}^\infty\hsparen{1-q_n}\hsparen{2q_n}^\ell
 =\frac{1-q_n}{1-2q_n}
\end{equation}
and
\begin{equation}\llabel{local-expectations}
 \max\hsset{\E\hsbrackets{\mathsf N_a^\vartheta},c_1\E\hsbrackets{\mathsf B_a^\vartheta}}
 \le64c_1\hsparen[\bigg]{1+\frac{m_n\hsparen{1-q_n}}{1-2q_n}}\le bn^{(2-\theta)/(1-\theta)}\dott
\end{equation}}
\argument{
 \lref{child-addresses}; \lref{local-blocks}; \lref{block-recurrence};
 the assumption that for all $a\in\mathbb I$ it holds that $J_{a,i}^\vartheta$, $\hsparen{\vartheta,i}\in\Theta\times\N$, are \iid;
}{that for all $a=\hsparen{d,\delta,n}\in\mathbb I$, $\vartheta,\eta\in\Theta$,
$j\in\hsset{0,1,\ldots,n}$, $B\in\mathcal B\hsparen{\hsclosedopen{0,\infty}}$ it holds that
\begin{equation}\llabel{work-laws}
 \hsparen{W_{a,j}^\vartheta}^{-1}\hsparen{B}
 \in\sigma\hsparen{J_{a,i}^{\varrho}\colon\varrho\in\mathfrak D_\vartheta,\ i\in\N}
 \qquad\text{and}\qquad
 \hsparen{W_{a,j}^\vartheta}_*\hsparen{\Prob}=\hsparen{W_{a,j}^\eta}_*\hsparen{\Prob}\dott
\end{equation}}
\argument{
 \lref{child-addresses}; \lref{local-blocks}; \lref{block-recurrence};
 \lref{local-expectations}; \lref{work-laws};
 the assumption that for all $a\in\mathbb I$ it holds that $J_{a,i}^\vartheta$, $\hsparen{\vartheta,i}\in\Theta\times\N$, are \iid;
 the fact that for all $\vartheta\in\Theta$, $k\in\N$ it holds that $\vartheta\notin\mathfrak D_{\alpha\hsparen{\vartheta,k}}$;
 Tonelli's theorem;
}{that for all $a=\hsparen{d,\delta,n}\in\mathbb I$, $\vartheta\in\Theta$, $j\in\hsset{1,2,\ldots,n}$ it holds that
\begin{equation}\llabel{child-expectation}
 \textstyle\E\hsbrackets[\bigg]{\sum\limits_{k=1}^{\mathsf N_a^\vartheta}W_{a,j-1}^{\alpha\hsparen{\vartheta,k}}}
 =\sum_{k=1}^\infty\Prob\hsparen{\mathsf N_a^\vartheta\ge k}\E\hsbrackets{W_{a,j-1}^\vartheta}
 =\E\hsbrackets{\mathsf N_a^\vartheta}\E\hsbrackets{W_{a,j-1}^\vartheta}
\end{equation}
and
\begin{equation}\llabel{mean-recurrence}
 \E\hsbrackets{W_{a,j}^\vartheta}\le bn^{(2-\theta)/(1-\theta)}\hsparen{D_{d,\delta}+\E\hsbrackets{W_{a,j-1}^\vartheta}}\dott
\end{equation}}
\argument{
 \lref{block-recurrence}; \lref{mean-recurrence};
 the fact that for all $n\in\N$, $j\in\hsset{0,1,\ldots,n}$ it holds that
 $bn^{(2-\theta)/(1-\theta)}\ge2$ and $\sum_{k=1}^j\hsparen{bn^{(2-\theta)/(1-\theta)}}^k\le2\hsparen{bn^{(2-\theta)/(1-\theta)}}^j$;
}{that for all $a=\hsparen{d,\delta,n}\in\mathbb I$, $\vartheta\in\Theta$, $j\in\hsset{0,1,\ldots,n}$ it holds that
\begin{equation}\llabel{root-bound}
 \E\hsbrackets{W_{a,j}^\vartheta}\le D_{d,\delta}\hsbrackets[\bigg]{\hsparen{bn^{(2-\theta)/(1-\theta)}}^j+\sum_{k=1}^j\hsparen{bn^{(2-\theta)/(1-\theta)}}^k}
 \le3D_{d,\delta}\hsparen{bn^{(2-\theta)/(1-\theta)}}^j\dott
\end{equation}}
\argument{
 \lref{root-bound};
 the assumption that for all $a=\hsparen{d,\delta,n}\in\mathbb I$ it holds that $K_a\le W_{a,n}^{\hsparen{0}}$;
 the fact that for all $n\in\N$ it holds that $bn^{(2-\theta)/(1-\theta)}\ge2$;
}{that for all $a=\hsparen{d,\delta,n}\in\mathbb I$ it holds that
\begin{equation}\llabel{root-charge-bound}
 \E\hsbrackets{K_a}\le3D_{d,\delta}\hsparen{bn^{(2-\theta)/(1-\theta)}}^{n}\le3D_{d,\delta}\hsparen{bn^{(2-\theta)/(1-\theta)}}^{n+1}\dott
\end{equation}}
\argument{
 \lref{local-expectations}; \lref{root-bound}; \lref{root-charge-bound};
 \cref{cor:cost:modules-modulus.accuracy,cor:cost:modules-modulus.evaluation,cor:cost:modules-modulus.fixed}
 in \cref{cor:cost:modules-modulus}
 (applied with $b\curvearrowleft b$,
 $\hsparen{\Lambda_a}_{a\in\mathbb I}\curvearrowleft\hsparen{bn^{(2-\theta)/(1-\theta)}}_{a=\hsparen{d,\delta,n}\in\mathbb I}$
 in the notation of \cref{cor:cost:modules-modulus});
 the fact that for all $\beta\in\hsparen{3(2-\theta)/(1-\theta),\infty}$ it holds that
 $\beta-3(2-\theta)/(1-\theta)>0$ and $3(2-\theta)/(1-\theta)+\hsparen{\beta-3(2-\theta)/(1-\theta)}=\beta$;
}{\lref{counts,finite,accuracy,evaluation,work}\dott}
\end{aproof}

\subsection{A single refinement index with prescribed allocations}
\label{sec:cost:budget-clock}

\begin{athm}{lemma}{lem:cost:three-blocks}
Let $\hsparen{\Omega,\mathcal F,\Prob}$ be a probability space,
let $A\in\hsparen{0,\infty}$, $p\in\hsparen{1,\infty}$, $\vartheta\in\hsbrackets{-A,A}$, $v,\alpha\in\hsclosedopen{0,\infty}$,
for every $i\in\hsset{1,2,3}$ let $E_i\in\mathcal F$ and let
$V_i\colon\Omega\to\R$ and $X_i\colon\Omega\to\R$ be \RVs,
assume that $\hsparen{V_i,\mathbf1_{E_i}}$, $i\in\hsset{1,2,3}$, are independent,
assume for all $i\in\hsset{1,2,3}$ that
\begin{equation}\llabel{inputs}
 X_i=V_i\mathbf1_{\Omega\backslash E_i},\qquad
 \LpNorm{V_i-\vartheta}_{L^p\hsparen{\Prob;\R}}\le v,
 \qquad\text{and}\qquad \Prob\hsparen{E_i}\le\alpha,
\end{equation}
and let $M\colon\Omega\to\R$ satisfy
$M=\clip_{-A,A}\hsparen{\operatorname{median}\hsparen{X_1,X_2,X_3}}$ \cfload[.]
Then
\begin{equation}\llabel{eq:cost:three-blocks}
 \LpNorm{M-\vartheta}_{L^2\hsparen{\Prob;\R}}
 \le6^{1/(2p)}v\sqrt{\frac{p}{p-1}}+2\sqrt6 A\alpha\ifnocf.
\end{equation}
\cfout[.]
\end{athm}
\begin{aproof}
\argument{
 \lref{inputs}; Markov's inequality;
}{that for all $i\in\hsset{1,2,3}$, $t\in\hsparen{0,\infty}$ it holds that
\begin{equation}\llabel{input-tail}
 \Prob\hsparen{\hsabs{X_i-\vartheta}>t}
 \le\Prob\hsparen{\hsabs{V_i-\vartheta}>t}+\Prob\hsparen{E_i}
 \le\hsparen[\Big]{\frac{v}{t}}^p+\alpha\dott
\end{equation}}
\argument{
 \lref{inputs}; \lref{input-tail};
 the assumption that $\hsparen{V_i,\mathbf1_{E_i}}$, $i\in\hsset{1,2,3}$, are independent;
 the assumption that $\vartheta\in\hsbrackets{-A,A}$;
 the fact that for all $t\in\hsparen{0,\infty}$ it holds that
 $\hsset{\hsabs{M-\vartheta}>t}\subseteq
 \bigcup_{i=1}^{2}\bigcup_{j=i+1}^{3}
 \hsparen{\hsset{\hsabs{X_i-\vartheta}>t}\cap\hsset{\hsabs{X_j-\vartheta}>t}}$;
}{that for all $t\in\hsparen{0,\infty}$ it holds that
\begin{equation}\llabel{eq:three-tail}
 \Prob\hsparen{\hsabs{M-\vartheta}>t}
 \le3\hsbrackets[\Big]{\hsparen[\Big]{\frac{v}{t}}^p+\alpha}^2
 \le6\hsparen[\Big]{\frac{v}{t}}^{2p}+6\alpha^2\dott
\end{equation}}
\argument{
 \lref{eq:three-tail};
 the fact that $\hsabs{M-\vartheta}\le2A$;
 Tonelli's theorem;
}{that for all $s\in\hsparen{v,\infty}$ it holds that
\begin{equation}\llabel{eq:three-second}
 \begin{aligned}
 \E\hsbrackets{\hsabs{M-\vartheta}^2}
 \le\int_0^\infty2t\min\hsset[\Big]{1,6\hsparen[\Big]{\frac{s}{t}}^{2p}}\dd t+24A^2\alpha^2=\frac{6^{1/p}p}{p-1}s^2+24A^2\alpha^2\dott
 \end{aligned}
\end{equation}}
\argument{
 \lref{eq:three-second};
}{\lref{eq:cost:three-blocks}\dott}
\end{aproof}

\begin{athm}{definition}{def:cost:dyadic-ceiling}
For every $x\in\hsparen{0,\infty}$ we denote by $\hsceil{ x}_2\in\N$ the natural number given by $\hsceil{ x}_2=2^{\min\hsset{k\in\N_0\colon 2^k\ge x}}$.
\end{athm}
\NewDocumentCommand{\dyadicceil}{o m}{%
  \cfadd{def:cost:dyadic-ceiling}%
  \IfValueTF{#1}{\hsceil[#1]{#2}}{\hsceil{#2}}_2}
\begin{athm}{setting}{set:cost:allocation}
Assume \cref{set:analytic:seeds}, let $I$ be a finite nonempty set, let $n\in\N$, $A,T\in\hsparen{0,\infty}$,
for every $N\in\N$ let $M_N^1,M_N^2,M_N^3,M_N^4\in\N$ satisfy
\begin{equation}\llabel{eq:cost:clock-outer}
 \hsparen{M_N^1,M_N^2,M_N^3,M_N^4}=\hsparen[\big]{4^N,64\hsparen{4^N},125000\hsparen{2^{4\max\hsset{0,N-3}}},2^{\hsfloor{2\max\hsset{0,N-3}/3}}},
\end{equation}
for every $a\in\N$, $j\in\hsset{1,2,\ldots,a}$ let $R_{a,j}\in\N$ satisfy
\begin{equation}\llabel{replications}
 R_{a,j}=
 \begin{cases}
 1&\colon j=1\\
 \dyadicceil[\Big]{\frac{\max\hsset{3,\hsceil{\log_2\hsparen{a+1}}}}{3}
 \hsparen[\big]{\frac a4}^{2a/\hsparen{2a-j}}}&\colon j\ge2,
 \end{cases}
\end{equation}
for every $a\in\N$ let $q_a,P_a\in\R$ satisfy
\begin{equation}\llabel{eq:cost:clock-inner}
 \textstyle q_a=\frac12-\frac{1}{64a}\qquad\text{and}\qquad
 P_a=\prod_{j=2}^a\hsbrackets[\Big]{1+\hsparen[\big]{16a+\frac12}R_{a,j}},
\end{equation}
for every $N\in\N$ let $\delta_N\in\N$ and for every $d\in\N$ let $Q_{d,N}\in\N$ satisfy
\begin{equation}\llabel{eq:cost:clock-depth}
 \delta_N=\max\hsset{a\in\hsset{1,2,\ldots,N}\colon M_N^4P_a\le M_N^3}
 \qquad\text{and}\qquad Q_{d,N}=\hsparen{d+1}^nM_N^1M_N^3,
\end{equation}
for every $\vartheta\in\Theta$ let $\hsparen{\boldsymbol\xi^\vartheta,V^\vartheta}\colon\Omega\to\hsparen{\R\times\hsparen{0,1}}^\N\times\hsparen{0,1}$
be a \RV\ with
\begin{equation}\llabel{seed-row}
 \boldsymbol\xi^\vartheta=\hsparen{\hsparen{\xi_{1,0}^\vartheta,\xi_{1,1}^\vartheta},
 \hsparen{\xi_{2,0}^\vartheta,\xi_{2,1}^\vartheta},\ldots}
 \qquad\text{and}\qquad\hsparen{V^\vartheta}_*\hsparen{\Prob}=\operatorname{Beta}\hsparen[\big]{\textstyle\frac12,\frac12}
\end{equation}
and assume for all $\omega\in\Omega$, $u,v\in\R$
with $\hsparen{u,v}=\hsparen{\xi_{1,0}^\vartheta\hsparen{\omega},\xi_{2,0}^\vartheta\hsparen{\omega}}$ that
\begin{equation}\llabel{time-fraction}
 V^\vartheta\hsparen{\omega}=
 \begin{cases}
 \displaystyle\frac{\hsparen{u^2-v^2}^2}{\hsparen{u^2+v^2}^2}&\colon uv\hsparen{u^2-v^2}\ne0\\
 \frac12&\colon uv\hsparen{u^2-v^2}=0,
 \end{cases}
\end{equation}
for every $a,\iota\in\N$, $\vartheta\in\Theta$ let $\zeta_{a,\iota}^\vartheta\colon\Omega\to\N_0$ be a \RV\ with
\begin{equation}\llabel{level}
 \hsparen{q_a}^{\zeta_{a,\iota}^\vartheta+1}<\xi_{1,1}^{\vartheta\mathbin{\tupleconcat}\hsparen{1,\iota,0}}\le\hsparen{q_a}^{\zeta_{a,\iota}^\vartheta}
 \qquad\text{and}\qquad
 \forall\,\ell\in\N_0\colon\Prob\hsparen{\zeta_{a,\iota}^\vartheta=\ell}=\hsparen{1-q_a}\hsparen{q_a}^\ell,
\end{equation}
for every $i\in I$ let $\chi_{i,1},\chi_{i,2},\chi_{i,3}\in\hsset{0,1}$,
for every $i\in I$, $d,N\in\N$ let
$\hsparen{\phi_{i,d,N},\psi_{i,d,N}}\colon \hsbrackets{0,T}\times\R^d\times\hsparen{\R\times\hsparen{0,1}}^\N\to\R^{d+1}\times\R$
and $\varphi_{i,d,N}\colon \hsbrackets{0,T}\times\R^d\times\R^d\times\hsparen{\R\times\hsparen{0,1}}^\N\to\R^{d+1}$ be measurable
and for every $b\in\hsset{0,1}$ let
$\mathbb F_{i,d,N,b}\colon \hsbrackets{0,T}\times\R^d\times\R^{d+1}\times\hsparen{\R\times\hsparen{0,1}}^\N\to\R^{2d\hsparen{1-b}+1}$ be measurable,
for every $\nu=\hsparen{i,d,N,a}\in I\times\N^3$, $\vartheta\in\Theta$ let
$\mathbf J_\nu^\vartheta\in\R^{\hsbrackets{0,T}\times\R^d\times\Omega}$,
for every $j\in\N_0$ let $Y_{\nu,j}^\vartheta\colon \hsbrackets{0,T}\times\R^d\times\Omega\to\R^{d+1}$
and $Z_{\nu,j}^\vartheta\colon \hsbrackets{0,T}\times\R^d\times\R^d\times\Omega\to\R^{d+1}$ be measurable,
and for every $j\in\N$, $b\in\hsset{0,1}$ let
$\Phi_{\nu,j,b}^\vartheta\in\hsparen{\R^{2d\hsparen{1-b}+1}}^{\hsbrackets{0,T}\times\R^d\times\Omega}$,
assume for all $\nu=\hsparen{i,d,N,a}\in I\times\N^3$, $\vartheta\in\Theta$,
$j\in\hsset{1,2,\ldots,a}$, $t\in\hsbrackets{0,T}$, $x,e\in\R^d$ that
$Y_{\nu,0}^\vartheta\hsparen{t,x}=Z_{\nu,0}^\vartheta\hsparen{t,x,e}=Z_{\nu,j}^\vartheta\hsparen{0,x,e}=0$,
$\mathbf J_\nu^\vartheta\hsparen{0,x}=0$, and
\begin{equation}\llabel{initial-entries}
 Y_{\nu,j}^\vartheta\hsparen{0,x}=\phi_{i,d,N}\hsparen{0,x,\boldsymbol\xi^{\vartheta\mathbin{\tupleconcat}\hsparen{0}}},
\end{equation}
assume for all $\nu=\hsparen{i,d,N,a}\in I\times\N^3$, $\vartheta\in\Theta$,
$j\in\hsset{1,2,\ldots,a}$, $b\in\hsset{0,1}$, $\hsparen{s,y}\in\hsbrackets{0,T}\times\R^d$,
$U=\hsparen{U_{\iota,r,h}}_{\hsparen{\iota,r,h}\in\N\times\N_0\times\hsset{0,1}}\in\hsparen{\hsparen{\R^{2d\hsparen{1-b}+1}}^\Omega}^{\N\times\N_0\times\hsset{0,1}}$ with
\begin{equation}\llabel{dyadic-observations}
 \textstyle\forall\,\iota\in\N,\ r\in\N_0,\ h\in\hsset{0,1}\colon
 U_{\iota,r,h}=\mathbb F_{i,d,N,b}\hsparen[\Big]{s,y,
 2^{-r}\sum_{k=h2^r+1}^{\hsparen{h+1}2^r}Y_{\nu,j-1}^{\vartheta\mathbin{\tupleconcat}\hsparen{1,\iota,2,k}}\hsparen{s,y},
 \boldsymbol\xi^{\vartheta\mathbin{\tupleconcat}\hsparen{1,\iota,1}}}
\end{equation}
that
\begin{equation}\llabel{observer-average}
 \Phi_{\nu,j,b}^\vartheta\hsparen{s,y}=
 \begin{cases}
 U_{1,0,0}&\colon j=1\\
 \frac{1}{R_{a,j}}\sum_{\iota=1}^{R_{a,j}}\hsbrackets[\Big]{U_{\iota,0,0}
 +\sum_{r=1}^{\zeta_{a,\iota}^\vartheta}\hsparen{q_a}^{-r}
 \hsparen[\big]{U_{\iota,r,0}-\frac{U_{\iota,r-1,0}+U_{\iota,r-1,1}}{2}}}&\colon j\ge2,
 \end{cases}
\end{equation}
assume for all $\nu=\hsparen{i,d,N,a}\in I\times\N^3$, $j\in\hsset{1,2,\ldots,a}$, $\vartheta\in\Theta$, $t\in\hsopenclosed{0,T}$,
$x,e\in\R^d$, $s\in\hsparen{0,t}^\Omega$, $y,g,u\in\hsparen{\R^d}^\Omega$, $v,z\in\hsparen{\R^{d+1}}^\Omega$,
$w=\hsparen{w_1,w_2}\in\hsparen{\R\times\R^d}^\Omega$ with
\begin{equation}\llabel{sample-point}
 g=\hsparen{\xi_{3,0}^\vartheta,\xi_{4,0}^\vartheta,\ldots,\xi_{d+2,0}^\vartheta},
 \qquad s=tV^\vartheta,\qquad y=x+\sqrt{2\hsparen{t-s}}\,g,
\end{equation}
\begin{equation}\llabel{combined-source}
 u\mathbin{\tupleconcat}v=\Phi_{\nu,j,0}^\vartheta\hsparen{s,y},\qquad
 w=Z_{\nu,j-1}^{\vartheta\mathbin{\tupleconcat}\hsparen{2}}\hsparen{s,y,u},\qquad\text{and}\qquad
 z=\sqrt{s}\,v+\hsparen{\hsparen{1-\chi_{i,1}}w_1,w_2}
\end{equation}
that
\begin{equation}\llabel{state}
 Y_{\nu,j}^\vartheta\hsparen{t,x}=\phi_{i,d,N}\hsparen{t,x,\boldsymbol\xi^{\vartheta\mathbin{\tupleconcat}\hsparen{0}}}
 +\begin{cases}
 \hsparen{t\Phi_{\nu,1,1}^\vartheta\hsparen{0,0},0,\ldots,0}&\colon j=\chi_{i,2}=1\\
 \pi\sqrt{t-s}\,z&\colon j>\chi_{i,2},
 \end{cases}
\end{equation}
\begin{equation}\llabel{mark}
 Z_{\nu,j}^\vartheta\hsparen{t,x,e}=\varphi_{i,d,N}\hsparen{t,x,e,\boldsymbol\xi^{\vartheta\mathbin{\tupleconcat}\hsparen{0}}}
 +\mathbf1_{\hsparen{\chi_{i,2},\infty}}\hsparen{j}\,2^{-1/2}\pi\sqrt t\hsinner{e,g}z,
\end{equation}
\begin{equation}\llabel{terminal-source}
 \text{and}\qquad
 \mathbf J_\nu^\vartheta\hsparen{t,x}=
 \begin{cases}
 t\Phi_{\nu,1,1}^\vartheta\hsparen{0,0}&\colon a=\chi_{i,3}=1\\
 \pi\sqrt{s\hsparen{t-s}}\,\Phi_{\nu,a,1}^\vartheta\hsparen{s,y}&\colon a>\chi_{i,3},
 \end{cases}
\end{equation}
for every $a,j\in\N$, $\vartheta\in\Theta$ let $\mathcal W_{a,j}^\vartheta\in\N^\Omega$,
assume for all $a\in\N$, $\vartheta\in\Theta$ that
\begin{equation}\llabel{tree-count}
 \mathcal W_{a,1}^\vartheta=1\qquad\text{and}\qquad
 \forall\,j\in\N\cap\hsopenclosed{1,a}\colon\mathcal W_{a,j}^\vartheta=
 1+\mathbf1_{\hsparen{0,a}}\hsparen{j}\mathcal W_{a,j-1}^{\vartheta\mathbin{\tupleconcat}\hsparen{2}}
 +\sum_{\iota=1}^{R_{a,j}}\sum_{k=1}^{2^{\zeta_{a,\iota}^\vartheta}}\mathcal W_{a,j-1}^{\vartheta\mathbin{\tupleconcat}\hsparen{1,\iota,2,k}},
\end{equation}
for every $d,N,j\in\N$ let $\mathsf{Nodes}_{d,N,j}\subseteq\Theta$ be finite,
assume for all $d,N\in\N$ that
\begin{equation}\llabel{root-addresses}
 \mathsf{Nodes}_{d,N,\delta_N}=\hsset{1}\times\hsset{1,2,3}\times\hsset{1,2,\ldots,M_N^1},
\end{equation}
assume for all $d,N\in\N$, $j\in\N\cap\hsopenclosed{1,\delta_N}$ that
\begin{multline}\llabel{child-addresses}
 \mathsf{Nodes}_{d,N,j-1}
 =\hsset{\vartheta\mathbin{\tupleconcat}\hsparen{1,\iota,2,k}\colon\vartheta\in\mathsf{Nodes}_{d,N,j},\
 \iota\in\N\cap\hsbrackets{1,R_{\delta_N,j}},\ k\in\N\cap\hsbrackets{1,2^{Q_{d,N}}}}\\
 {}\cup\hsset{\vartheta\mathbin{\tupleconcat}\hsparen{2}\colon\hsparen{\vartheta\in\mathsf{Nodes}_{d,N,j}}\land\hsparen{j<\delta_N}},
\end{multline}
for every $d,N\in\N$ let $\mathsf{Addr}_{d,N}\subseteq\Theta$ satisfy
\begin{multline}\llabel{seed-addresses}
 \mathsf{Addr}_{d,N}=\hsparen{\hsset{2}\times\hsset{1,2,\ldots,M_N^2}}\\
 {}\cup\textstyle\bigcup_{j=1}^{\delta_N}\bigcup_{\vartheta\in\mathsf{Nodes}_{d,N,j}}
 \hsbrackets[\big]{\hsset{\vartheta,\vartheta\mathbin{\tupleconcat}\hsparen{0}}\cup
 \hsset{\vartheta\mathbin{\tupleconcat}\hsparen{1,\iota,b}\colon \iota\in\hsset{1,2,\ldots,R_{\delta_N,j}},\ b\in\hsset{0,1}}},
\end{multline}
let $c_1,c_2\in\hsparen{0,\infty}$, $\kappa\in\N_0$,
and for every $i\in I$, $d,N\in\N$ let $\mathfrak A_{i,d,N}\in\mathsf{Procedure}$,
for every $\iota\in\hsset{1,2,3}$, $k\in\hsset{1,2,\ldots,M_N^1}$ let $\mathfrak J_{i,d,N,\iota,k}\in\mathsf{Procedure}$
satisfy for all $x\in\R^d$, $\omega\in\Omega$ that
$\forall\,p\in\hsset{\mathfrak A_{i,d,N},\mathfrak J_{i,d,N,\iota,k}}\colon
\hsparen{\mathsf{Input}_p,\mathsf{Seed}_p,\mathsf{Dim}_p,\mathsf{OutDim}_p}=\hsparen{\R^d,\Omega,d,1}$,
$\mathsf{record}_{\mathfrak J_{i,d,N,\iota,k}}\hsparen{x,\omega}\in\hsset{\varnothing}\cup\bigcup_{m=1}^\infty\hsset{0,1}^m$,
$\mathsf{Result}_{\mathfrak J_{i,d,N,\iota,k}}\hsparen{x,\omega}=\hsparen{\mathbf J_{\hsparen{i,d,N,\delta_N}}^{\hsparen{1,\iota,k}}\hsparen{T,x,\omega}}$, and
\begin{equation}\llabel{root-trace}
 \work\hsparen{\mathsf{record}_{\mathfrak J_{i,d,N,\iota,k}}\hsparen{x,\omega}}
 \le c_1\hsparen{d+1}^n\mathcal W_{\delta_N,\delta_N}^{\hsparen{1,\iota,k}}\hsparen{\omega},
\end{equation}
for every $\iota\in\hsset{1,2,3}$ let $\mathcal L_{i,d,N,\iota}\colon\R^d\times\Omega\to\N_0$
satisfy for all $x\in\R^d$, $\omega\in\Omega$, $B\in\mathcal B\hsparen{\N_0}$ that
$\hsparen{\mathcal L_{i,d,N,\iota}}^{-1}\hsparen{B}
\in\mathcal B\hsparen{\R^d}\otimes\sigma\hsparen{\boldsymbol\xi^\vartheta\colon\vartheta\in\mathfrak T_{\hsparen{1,\iota}}}$ and
\begin{equation}\llabel{full-charge}
 \mathcal L_{i,d,N,\iota}\hsparen{x,\omega}=M_N^1+
 \textstyle\sum_{k=1}^{M_N^1}\work\hsparen{\mathsf{record}_{\mathfrak J_{i,d,N,\iota,k}}\hsparen{x,\omega}},
\end{equation}
let $\Psi_{i,d,N}\colon\R^d\times\Omega\to\R$ satisfy for all $x\in\R^d$ that
\begin{equation}\llabel{output}
 \begin{split}
 \Psi_{i,d,N}\hsparen{x}&=\frac1{M_N^2}\hsbrackets[\Big]{\textstyle\sum_{k=1}^{M_N^2}\psi_{i,d,N}\hsparen{T,x,\boldsymbol\xi^{\hsparen{2,k}}}}\\
 &\quad{}+\clip_{-A,A}\hsparen[\bigg]{\operatorname*{median}\nolimits_{\iota\in\hsset{1,2,3}}
 \hsparen[\bigg]{\frac{\mathbf1_{\hsbrackets{0,Q_{d,N}}}\hsparen{\mathcal L_{i,d,N,\iota}\hsparen{x}}}{M_N^1}
 \textstyle\sum_{k=1}^{M_N^1}\mathbf J_{\hsparen{i,d,N,\delta_N}}^{\hsparen{1,\iota,k}}\hsparen{T,x}}},
 \end{split}
\end{equation}
let $\mathsf{Config}_{i,d,N}=\hsset{0,1,\ldots,\mathsf{Lines}_{\mathfrak A_{i,d,N}}}\times\R^{\mathsf{Reg}_{\mathfrak A_{i,d,N}}}$,
let $\mathsf{Read}_{i,d,N}\colon\mathsf{Config}_{i,d,N}\to
\hsset{\varnothing}\cup\hsparen{\mathsf{Addr}_{d,N}\times\hsset{0,1}}$ and
$\mathsf{Next}_{i,d,N}\colon\mathsf{Config}_{i,d,N}\times\R\to
\mathsf{Config}_{i,d,N}\times\hsclosedopen{0,\infty}$ be measurable,
assume for all $x\in\R^d$, $\omega\in\Omega$,
$j\in\N_0$, $u=\hsparen{u_0,\ldots,u_{j+1}}\in\hsparen{\mathsf{Config}_{i,d,N}}^{j+2}$,
$\vartheta\in\mathsf{Addr}_{d,N}$, $b\in\hsset{0,1}$, $k\in\N$, $\gamma\in\R$
with $j<\mathsf{length}_{\mathfrak A_{i,d,N}}\hsparen{x,\omega}$, $\gamma=\mathsf{fee}_{\mathfrak A_{i,d,N}}\hsparen{x,\omega,j}$,
$\mathsf{Read}_{i,d,N}\hsparen{u_j}\in\hsset{\varnothing,\hsparen{\vartheta,b}}$,
$\forall\,r\in\hsset{0,1,\ldots,j+1}\colon\mathsf{path}_{\mathfrak A_{i,d,N}}\hsparen{x,\omega,r}=u_r\mathbin{\tupleconcat}\hsparen{\omega}$, and
$k=1+\#\hsset{r\in\N_0\cap\hsclosedopen{0,j}\colon\mathsf{Read}_{i,d,N}\hsparen{u_r}=\hsparen{\vartheta,b}}$
that
\begin{equation}\llabel{scalar-reads}
 \begin{cases}
 \hsparen{u_{j+1},\gamma}=\mathsf{Next}_{i,d,N}\hsparen{u_j,0}
 &\colon\mathsf{Read}_{i,d,N}\hsparen{u_j}=\varnothing\\
 \hsparen{\gamma=1}\land
 \hsparen{\hsparen{u_{j+1},\gamma}=\mathsf{Next}_{i,d,N}\hsparen{u_j,\xi_{k,b}^\vartheta\hsparen{\omega}}}
 &\colon\mathsf{Read}_{i,d,N}\hsparen{u_j}=\hsparen{\vartheta,b},
 \end{cases}
\end{equation}
and assume for all $x\in\R^d$, $\omega\in\Omega$ that
$\mathsf{length}_{\mathfrak A_{i,d,N}}\hsparen{x,\omega}<\infty$,
$\mathsf{Result}_{\mathfrak A_{i,d,N}}\hsparen{x,\omega}=\hsparen{\Psi_{i,d,N}\hsparen{x,\omega}}$, and
\begin{equation}\llabel{program-work}
 \begin{split}
 \work\hsparen{\mathsf{record}_{\mathfrak A_{i,d,N}}\hsparen{x,\omega}}
 &\le c_2\hsparen{d+1}^n\hsparen{1+N}^{\kappa}
 +M_N^2\hsbrackets{1+c_1\hsparen{d+1}^n}+16\\
 &\quad{}+\textstyle\sum_{\iota=1}^3\min\hsset{3\mathcal L_{i,d,N,\iota}\hsparen{x,\omega},3Q_{d,N}+1}\ifnocf.
 \end{split}
\end{equation}
\cfload[.]
\end{athm}

\begin{athm}{proposition}{prop:cost:clock-modules}
Assume \cref{set:cost:allocation}, let $K_0,K_1,K_2,K_3\in\hsclosedopen{1,\infty}$,
$K_4,K_5,K_6\in\hsparen{0,\infty}$,
for every $i\in I$, $d\in\N$ let $u_{i,d}\in\R^{\hsbrackets{0,T}\times\R^d}$,
assume for all $i\in I$, $d,N\in\N$, $b\in\hsset{0,1}$, $t\in\hsbrackets{0,T}$, $x,e\in\R^d$, $z,y\in\R^{d+1}$ that
$\LpNorm{\phi_{i,d,N}\hsparen{t,x,\boldsymbol\xi^{\hsparen{0,0}}}}_{L^2\hsparen{\Prob;\R^{d+1}}}\le K_2$,
$\LpNorm{\varphi_{i,d,N}\hsparen{t,x,e,\boldsymbol\xi^{\hsparen{0,0}}}}_{L^2\hsparen{\Prob;\R^{d+1}}}\le2^{-1/2}K_2\hsabs{e}$,
$\LpNorm{\mathbb F_{i,d,N,b}\hsparen{t,x,z,\boldsymbol\xi^{\hsparen{0,0}}}}_{L^2\hsparen{\Prob;\R^{2d\hsparen{1-b}+1}}}\le K_1$, and
\begin{equation}\llabel{module-bounds}
 \LpNorm{\mathbb F_{i,d,N,b}\hsparen{t,x,z,\boldsymbol\xi^{\hsparen{0,0}}}-\mathbb F_{i,d,N,b}\hsparen{t,x,y,\boldsymbol\xi^{\hsparen{0,0}}}}_{L^2\hsparen{\Prob;\R^{2d\hsparen{1-b}+1}}}
 \le K_0\hsabs{z-y},
\end{equation}
assume for all $\nu=\hsparen{i,d,N,a}\in I\times\N^3$, $x\in\R^d$ that
$\LpNorm{\psi_{i,d,N}\hsparen{T,x,\boldsymbol\xi^{\hsparen{0,0}}}}_{L^2\hsparen{\Prob;\R}}\le K_3$,
$\E\hsbrackets{\hsabs{\mathbf J_\nu^{\hsparen{0}}\hsparen{T,x}}}<\infty$,
$\hsabs{\E\hsbrackets{\mathbf J_\nu^{\hsparen{0}}\hsparen{T,x}}}\le A$, and
\begin{equation}\llabel{module-bias}
 \hsabs{\E\hsbrackets{\psi_{i,d,N}\hsparen{T,x,\boldsymbol\xi^{\hsparen{0,0}}}}+\E\hsbrackets{\mathbf J_\nu^{\hsparen{0}}\hsparen{T,x}}-u_{i,d}\hsparen{T,x}}
 \le\frac{K_4\hsparen{K_5}^a}{\Gamma\hsparen{1+0.5a}}+K_6\,2^{-N},
\end{equation}
and for every $i\in I$, $d,N\in\N$ let $\mathbf v_{i,d,N}\colon\hsbrackets{0,T}\times\R^d\times\Omega\to\R$
and $\mathcal T_{i,d,N}\colon\R^d\times\Omega\to\mathsf{Trace}$ satisfy for all $t\in\hsbrackets{0,T}$, $x\in\R^d$ that
\begin{equation}\llabel{program-output}
 \mathbf v_{i,d,N}\hsparen{t,x}=\Psi_{i,d,N}\hsparen{x}
 \qquad\text{and}\qquad
 \mathcal T_{i,d,N}\hsparen{x}=\mathsf{record}_{\mathfrak A_{i,d,N}}\hsparen{x}\ifnocf.
\end{equation}
\cfload[.]
Then there exist $\mathfrak c_1,\mathfrak c_2,\mathfrak c_3\in\hsparen{0,\infty}$ such that
\begin{enumerate}[label=(\roman*)]
\item\llabel{expected-root} it holds for all $a\in\N$, $\vartheta\in\Theta$ that $\E\hsbrackets{\mathcal W_{a,a}^\vartheta}\le2P_a$,
\item\llabel{measurable} it holds for all $i\in I$, $d,N\in\N$ that $\mathbf v_{i,d,N}$ is measurable,
\item\llabel{finite-seed} it holds for all $i\in I$, $d,N\in\N$ that $\mathbf v_{i,d,N}\hsparen{T,\cdot}$ has a \finiteseed,
\item\llabel{finite-trace} it holds for all $i\in I$, $d,N\in\N$, $x\in\R^d$ that
$\mathcal T_{i,d,N}\hsparen{x}\in\hsparen{\mathsf{Trace}\backslash\hsset{\infty}}^\Omega$,
\item\llabel{evaluation} it holds for all $i\in I$, $d,N\in\N$, $x\in\R^d$ that
$\mathsf{Result}_{\mathfrak A_{i,d,N}}\hsparen{x}=\hsparen{\mathbf v_{i,d,N}\hsparen{T,x}}$,
\item\llabel{error-work} it holds for all $i\in I$, $d,N\in\N$ that
$\sup_{x\in\R^d}\LpNorm{\mathbf v_{i,d,N}\hsparen{T,x}-u_{i,d}\hsparen{T,x}}_{L^2\hsparen{\Prob;\R}}\le \mathfrak c_1\,4^{-N/3}$,
\item\llabel{work} it holds for all $i\in I$, $d,N\in\N$ that
$\sup_{x\in\R^d,\,\omega\in\Omega}\work\hsparen{\mathcal T_{i,d,N}\hsparen{x,\omega}}\le \mathfrak c_2\hsparen{d+1}^{n}2^{6N}$, and
\item\llabel{accuracy} for all $d\in\N$, $\varepsilon\in\hsopenclosed{0,1}$ there exists $N\in\N$ such that
\setlength{\rightskip}{0pt plus 2em}%
$\sup_{i\in I,\,x\in\R^d}\LpNorm{\mathbf v_{i,d,N}\hsparen{T,x}-u_{i,d}\hsparen{T,x}}_{L^2\hsparen{\Prob;\R}}\le\varepsilon$ and
$\sup_{i\in I,\,x\in\R^d,\,\omega\in\Omega}\work\hsparen{\mathcal T_{i,d,N}\hsparen{x,\omega}}\le \mathfrak c_3\hsparen{d+1}^{n}\varepsilon^{-9}$.
\end{enumerate}
\cfout
\end{athm}
\begin{aproof}
\csname @cref@compressfalse\endcsname
Throughout this proof let $\lambda,\mathfrak C\in\R$ satisfy
\begin{equation}\llabel{input-calibration}
 \lambda=\max\hsset{\hsparen{8\pi K_1}^2,4T\hsparen{8\pi K_1}^4}
 \qquad\text{and}\qquad
 \mathfrak C=K_1+64K_0\hsparen{K_2+1}\exp\hsparen{\lambda T},
\end{equation}
let $\mathfrak a=2^{\hsceil{3\hsparen{32\mathfrak C/K_1}^3}}$,
for every $a\in\N$ let $\mathfrak e_a=K_4\hsparen{K_5}^a\hsbrackets{\Gamma\hsparen{1+0.5a}}^{-1}
+2A\mathbf1_{\hsparen{0,\mathfrak a}}\hsparen{a}$,
and for every $a\in\N$, $j\in\hsset{0,1,\ldots,a}$ let $p_{a,j}=2-\hsbrackets{2a}^{-1}j$ \cfload.
\startnewargseq
\argument{\lref{input-calibration};
}{that for all $a\in\N$ with $a\ge\mathfrak a$ it holds that
\begin{equation}\llabel{adequate-count}
 1\le\hsparen[\Big]{\frac{32\mathfrak C}{K_1}}^3\le\log_8\hsparen{a+1}
 \le\frac{\max\hsset{3,\hsceil{\log_2\hsparen{a+1}}}}{3}\dott
\end{equation}}
In the following let $\Xi\colon\Theta\times\Omega\to
\hsparen{\hsparen{\R\times\hsparen{0,1}}^\N}^{\hsset{\varnothing}\cup\Theta}$
satisfy for all $\vartheta\in\Theta$, $\eta\in\hsset{\varnothing}\cup\Theta$ that
\begin{equation}\llabel{seed-shifts}
 \coord{\Xi\hsparen{\vartheta}}{\eta}
 =\boldsymbol\xi^{\vartheta\mathbin{\tupleconcat}\eta}
\end{equation}
and for every $\nu=\hsparen{i,d,N,a}\in I\times\N^3$,
$j\in\hsset{0,1,\ldots,a}$ let $H_{\nu,j}\colon\hsbrackets{0,T}\times\hsparen{\R^d}^2\times\Theta\times\Omega\to\hsparen{\R^{d+1}}^2\times\N\times\R$
satisfy for all $t\in\hsbrackets{0,T}$, $x,e\in\R^d$, $\vartheta\in\Theta$ that
\begin{equation}\llabel{joint-variables}
 H_{\nu,j}\hsparen{t,x,e,\vartheta}=
 \hsparen{Y_{\nu,j}^\vartheta\hsparen{t,x},Z_{\nu,j}^\vartheta\hsparen{t,x,e},
 \mathcal W_{a,\max\hsset{1,j}}^\vartheta,\mathbf1_{\hsset{a}}\hsparen{j}\mathbf J_\nu^\vartheta\hsparen{t,x}}\ifnocf.
\end{equation}
\cfload[.]
\startnewargseq
\argument{
 \cref{set:analytic:seeds.extensions}; \cref{set:cost:allocation.seed-row}; \lref{seed-shifts};
 the assumption that $\xi_{k,b}^\vartheta$, $\hsparen{\vartheta,k,b}\in\Theta\times\N\times\hsset{0,1}$, are independent;
 the assumption that for all $\vartheta\in\Theta$, $k\in\N$ it holds that
 $\hsparen{\xi_{k,0}^\vartheta}_*\hsparen{\Prob}=\mathcal N\hsparen{0,1}$ and
 $\hsparen{\xi_{k,1}^\vartheta}_*\hsparen{\Prob}=\operatorname{Unif}\hsparen{\hsparen{0,1}}$;
}{that for all $\vartheta,\eta\in\Theta$, $\gamma\in\hsset{\varnothing}\cup\Theta$,
$D\in\sigma\hsparen{\Xi}$ it holds that
$\coord{\Xi\hsparen{\vartheta\mathbin{\tupleconcat}\eta}}{\gamma}
=\coord{\Xi\hsparen{\vartheta}}{\eta\mathbin{\tupleconcat}\gamma}$,
$\hsset{\hsparen{\theta,v}\in\Theta\times\Omega\colon\hsparen{\theta\mathbin{\tupleconcat}\eta,v}\in D}\in\sigma\hsparen{\Xi}$,
$\sigma\hsparen{\Xi\hsparen{\vartheta}}=\sigma\hsparen{\boldsymbol\xi^\theta\colon\theta\in\mathfrak T_\vartheta}$, and
\begin{equation}\llabel{shift-laws}
 \hsparen{\Xi\hsparen{\vartheta}}_*\hsparen{\Prob}
 =\hsparen{\Xi\hsparen{\eta}}_*\hsparen{\Prob}\dott
\end{equation}}
We claim that for all $j\in\N_0$, $\nu=\hsparen{i,d,N,a}\in I\times\N^3$, $D\in\mathcal B\hsparen{\hsparen{\R^{d+1}}^2\times\N\times\R}$ with $j\le a$ it holds that
\begin{equation}\llabel{joint-measurable}
 \hsparen{H_{\nu,j}}^{-1}\hsparen{D}\in\mathcal B\hsparen{\hsbrackets{0,T}\times\hsparen{\R^d}^2}\otimes\sigma\hsparen{\Xi}\ifnocf.
\end{equation}
\cfload[.]
We now prove \lref{joint-measurable} by induction on $j\in\N_0$.
For the base case $j=0$:
\startnewargseq
\argument{
 \cref{set:cost:allocation.initial-entries}; \cref{set:cost:allocation.tree-count}; \lref{joint-variables};
}{that for all $\nu=\hsparen{i,d,N,a}\in I\times\N^3$, $t\in\hsbrackets{0,T}$, $x,e\in\R^d$, $\vartheta\in\Theta$, $D\in\mathcal B\hsparen{\hsparen{\R^{d+1}}^2\times\N\times\R}$ it holds that
\begin{equation}\llabel{joint-base}
 H_{\nu,0}\hsparen{t,x,e,\vartheta}=\hsparen{0,0,1,0}
 \qquad\text{and}\qquad
 \hsparen{H_{\nu,0}}^{-1}\hsparen{D}\in\mathcal B\hsparen{\hsbrackets{0,T}\times\hsparen{\R^d}^2}\otimes\sigma\hsparen{\Xi}\dott
\end{equation}}
This proves \lref{joint-measurable} in the base case $j=0$.
For the induction step we assume that there exists $\ell\in\N_0$ which satisfies for all
$\nu=\hsparen{i,d,N,a}\in I\times\N^3$, $D\in\mathcal B\hsparen{\hsparen{\R^{d+1}}^2\times\N\times\R}$ with $\ell\le a$ that
\begin{equation}\llabel{joint-hypothesis}
 \hsparen{H_{\nu,\ell}}^{-1}\hsparen{D}\in\mathcal B\hsparen{\hsbrackets{0,T}\times\hsparen{\R^d}^2}\otimes\sigma\hsparen{\Xi}\ifnocf.
\end{equation}
\cfload[.]
\startnewargseq
\argument{
 \cref{set:cost:allocation.seed-row}; \cref{set:cost:allocation.level}; \cref{set:cost:allocation.dyadic-observations};
 \cref{set:cost:allocation.observer-average}; \lref{seed-shifts}; \lref{joint-variables};
 \lref{shift-laws}; \lref{joint-hypothesis};
 the assumption that for all $i\in I$, $d,N\in\N$, $b\in\hsset{0,1}$ it holds that $\mathbb F_{i,d,N,b}$ is measurable;
}{that for all $\nu=\hsparen{i,d,N,a}\in I\times\N^3$, $b\in\hsset{0,1}$,
$D\in\mathcal B\hsparen{\R^{2d\hsparen{1-b}+1}}$ with $\ell<a$ it holds that
\begin{equation}\llabel{joint-observer}
 \hsset{\hsparen{s,y,\vartheta,\omega}\in\hsbrackets{0,T}\times\R^d\times\Theta\times\Omega\colon
 \Phi_{\nu,\ell+1,b}^\vartheta\hsparen{s,y,\omega}\in D}\in\mathcal B\hsparen{\hsbrackets{0,T}\times\R^d}\otimes\sigma\hsparen{\Xi}\dott
\end{equation}}
\argument{
 \cref{set:cost:allocation.seed-row}; \cref{set:cost:allocation.time-fraction}; \cref{set:cost:allocation.level};
 \cref{set:cost:allocation.initial-entries}; \cref{set:cost:allocation.sample-point};
 \cref{set:cost:allocation.combined-source}; \cref{set:cost:allocation.state};
 \cref{set:cost:allocation.mark}; \cref{set:cost:allocation.terminal-source};
 \cref{set:cost:allocation.tree-count}; \lref{seed-shifts}; \lref{joint-variables};
 \lref{shift-laws}; \lref{joint-hypothesis}; \lref{joint-observer};
 the assumption that for all $i\in I$, $d,N\in\N$ it holds that $\phi_{i,d,N}$ and $\varphi_{i,d,N}$ are measurable;
}{that for all $\nu=\hsparen{i,d,N,a}\in I\times\N^3$, $D\in\mathcal B\hsparen{\hsparen{\R^{d+1}}^2\times\N\times\R}$ with $\ell+1\le a$ it holds that
\begin{equation}\llabel{joint-successor}
 \hsparen{H_{\nu,\ell+1}}^{-1}\hsparen{D}\in\mathcal B\hsparen{\hsbrackets{0,T}\times\hsparen{\R^d}^2}\otimes\sigma\hsparen{\Xi}\dott
\end{equation}}
\argument{\lref{joint-base}; \lref{joint-successor}; induction;}{\lref{joint-measurable}\dott}
\startnewargseq
\argument{
 \cref{set:analytic:seeds.extensions}; \cref{set:cost:allocation.seed-row}; \cref{set:cost:allocation.level};
 \cref{set:cost:allocation.dyadic-observations}; \cref{set:cost:allocation.observer-average};
 \lref{seed-shifts}; \lref{joint-variables}; \lref{shift-laws}; \lref{joint-measurable};
 the assumption that for all $i\in I$, $d,N\in\N$, $b\in\hsset{0,1}$ it holds that $\mathbb F_{i,d,N,b}$ is measurable;
 the fact that for all $\vartheta\in\Theta$, $\iota,k\in\N$ it holds that
 $\mathfrak T_{\vartheta\mathbin{\tupleconcat}\hsparen{1,\iota,2,k}}\subseteq\mathfrak T_{\vartheta\mathbin{\tupleconcat}\hsparen{1}}$;
 the Doob--Dynkin lemma;
}{that for all $\nu=\hsparen{i,d,N,a}\in I\times\N^3$, $j\in\hsset{0,1,\ldots,a}$, $k\in\hsset{1,2,\ldots,a}$,
$b\in\hsset{0,1}$, $\vartheta,\eta\in\Theta$, $t\in\hsbrackets{0,T}$, $x,e\in\R^d$, $D\in\mathcal B\hsparen{\hsparen{\R^{d+1}}^2\times\N\times\R}$,
$\mathcal D\in\mathcal B\hsparen{\R^{2d\hsparen{1-b}+1}}$ it holds that
$\hsset{\hsparen{s,y,v,\omega}\in\hsbrackets{0,T}\times\hsparen{\R^d}^2\times\Omega\colon H_{\nu,j}\hsparen{s,y,v,\vartheta,\omega}\in D}
\in\mathcal B\hsparen{\hsbrackets{0,T}\times\hsparen{\R^d}^2}\otimes\sigma\hsparen{\Xi\hsparen{\vartheta}}$,
$\hsparen{\Phi_{\nu,k,b}^\vartheta}^{-1}\hsparen{\mathcal D}\in
\mathcal B\hsparen{\hsbrackets{0,T}\times\R^d}\otimes\sigma\hsparen{\Xi\hsparen{\vartheta\mathbin{\tupleconcat}\hsparen{1}}}$, and
\begin{equation}\llabel{subtree-laws}
 \hsparen{H_{\nu,j}\hsparen{t,x,e,\vartheta}}_*\hsparen{\Prob}
 =\hsparen{H_{\nu,j}\hsparen{t,x,e,\eta}}_*\hsparen{\Prob}\dott
\end{equation}}
We claim that for all $\nu=\hsparen{i,d,N,a}\in I\times\N^3$, $j\in\hsset{1,2,\ldots,a}$, $b\in\hsset{0,1}$,
$\vartheta\in\Theta$, $s\in\hsbrackets{0,T}$, $y\in\R^d$ with $a\ge\mathfrak a$ and
$\LpNorm{Y_{\nu,j-1}^{\hsparen{0}}\hsparen{s,y}}_{L^{p_{a,j-1}}\hsparen{\Prob;\R^{d+1}}}\le4\hsparen{K_2+1}\exp\hsparen{\lambda T}$ it holds that
\begin{equation}\llabel{observer-claim}
 \LpNorm{\Phi_{\nu,j,b}^\vartheta\hsparen{s,y}}_{L^{p_{a,j}}\hsparen{\Prob;\R^{2d\hsparen{1-b}+1}}}\le2K_1\ifnocf.
\end{equation}
\cfload[.]
In the following let $\nu=\hsparen{i,d,N,a}\in I\times\N^3$, $j\in\hsset{1,2,\ldots,a}$, $b\in\hsset{0,1}$,
$\vartheta\in\Theta$, $s\in\hsbrackets{0,T}$, $y\in\R^d$ satisfy
\begin{equation}\llabel{observer-data}
 a\ge\mathfrak a\qquad\text{and}\qquad
 \LpNorm{Y_{\nu,j-1}^{\hsparen{0}}\hsparen{s,y}}_{L^{p_{a,j-1}}\hsparen{\Prob;\R^{d+1}}}\le4\hsparen{K_2+1}\exp\hsparen{\lambda T},
\end{equation}
for every $\iota,k\in\N$ let $X_{\iota,k}\colon\Omega\to\R^{d+1}$ satisfy
$X_{\iota,k}=Y_{\nu,j-1}^{\vartheta\mathbin{\tupleconcat}\hsparen{1,\iota,2,k}}\hsparen{s,y}$,
for every $\iota\in\N$, $m\in\N_0$, $f\in\hsset{0,1}$ let
$\mathbf X_{\iota,m,f}\colon\Omega\to\R^{d+1}$ and $U_{\iota,m,f}\colon\Omega\to\R^{2d\hsparen{1-b}+1}$ satisfy
\begin{equation}\llabel{observer-halves}
 \textstyle\mathbf X_{\iota,m,f}=2^{-m}\sum_{k=1}^{2^m}X_{\iota,f2^m+k}
 \qquad\text{and}\qquad
 U_{\iota,m,f}=\mathbb F_{i,d,N,b}\hsparen{s,y,\mathbf X_{\iota,m,f},\boldsymbol\xi^{\vartheta\mathbin{\tupleconcat}\hsparen{1,\iota,1}}},
\end{equation}
for every $\iota\in\N$, $m\in\N_0$ let $\Delta_{\iota,m}\colon\Omega\to\R^{2d\hsparen{1-b}+1}$ satisfy
\begin{equation}\llabel{observer-differences}
 \Delta_{\iota,m}=\begin{cases}
 U_{\iota,0,0}&\colon m=0\\
 U_{\iota,m,0}-\frac{U_{\iota,m-1,0}+U_{\iota,m-1,1}}{2}&\colon m\ge1,
 \end{cases}
\end{equation}
and for every $\iota\in\N$ let $\mathsf S_\iota\colon\Omega\to\R^{2d\hsparen{1-b}+1}$ satisfy
$\mathsf S_\iota=\sum_{m=0}^{\zeta_{a,\iota}^\vartheta}\hsparen{q_a}^{-m}\Delta_{\iota,m}$ \cfload.
\startnewargseq
\argument{\cref{set:analytic:seeds.extensions}; \cref{set:cost:allocation.seed-row};
 \cref{set:cost:allocation.level}; \lref{seed-shifts}; \lref{joint-variables}; \lref{shift-laws}; \lref{subtree-laws}; \lref{observer-halves}; \lref{observer-differences};
 the assumption that $\mathbb F_{i,d,N,b}$ is measurable;
 the assumption that $\xi_{k,l}^\eta$, $\hsparen{\eta,k,l}\in\Theta\times\N\times\hsset{0,1}$, are independent;
 the fact that for all $\eta,\gamma\in\hsparen{\N\times\hsset{0,1}}\cup\hsparen{\N\times\hsset{2}\times\N}$
 with $\eta\ne\gamma$ it holds that
 $\mathfrak T_{\vartheta\mathbin{\tupleconcat}\hsparen{1}\mathbin{\tupleconcat}\eta}\cap
 \mathfrak T_{\vartheta\mathbin{\tupleconcat}\hsparen{1}\mathbin{\tupleconcat}\gamma}=\varnothing$;
}{that for all $\iota\in\N$ it holds that
$\hsparen{\mathsf S_1,\mathsf S_2,\ldots}_*\hsparen{\Prob}=\hsparen{\hsparen{\mathsf S_1}_*\hsparen{\Prob}}^{\otimes\N}$,
$\hsparen{\zeta_{a,\iota}^\vartheta,\hsparen{\Delta_{\iota,0},\Delta_{\iota,1},\ldots}}_*\hsparen{\Prob}
=\hsparen{\zeta_{a,\iota}^\vartheta}_*\hsparen{\Prob}\otimes\hsparen{\Delta_{\iota,0},\Delta_{\iota,1},\ldots}_*\hsparen{\Prob}$, and
\begin{equation}\llabel{observer-product}
 \hsparen{\zeta_{a,\iota}^\vartheta,\boldsymbol\xi^{\vartheta\mathbin{\tupleconcat}\hsparen{1,\iota,1}},
 \hsparen{X_{\iota,1},X_{\iota,2},\ldots}}_*\hsparen{\Prob}
 =\hsparen{\zeta_{a,\iota}^\vartheta}_*\hsparen{\Prob}\otimes\hsparen{\boldsymbol\xi^{\hsparen{0,0}}}_*\hsparen{\Prob}
 \otimes\hsparen[\big]{\hsparen{Y_{\nu,j-1}^{\hsparen{0}}\hsparen{s,y}}_*\hsparen{\Prob}}^{\otimes\N}\dott
\end{equation}}
\argument{\cref{set:cost:allocation.eq:cost:clock-inner}; \lref{input-calibration};
 the fact that for all $z\in\hsbrackets{0,1/2}$ it holds that $\log_2\hsparen{1-z}\ge-2z$;
 the fact that for all $z\in\hsbrackets{0,1}$ it holds that $1-2^{-z}\ge z/2$;
}{that $3/2\le p_{a,j}<p_{a,j-1}\le2$, $q_a2^{1-1/p_{a,j-1}}\le2^{-1/2}$,
$1-\hsparen{q_a}^{1-p_{a,j}}2^{p_{a,j}/p_{a,j-1}-p_{a,j}}\ge\hsbrackets{16a}^{-1}$, and
\begin{equation}\llabel{observer-gap}
 -\log_2\hsparen[\big]{\hsparen{q_a}^{1-p_{a,j}}2^{p_{a,j}/p_{a,j-1}-p_{a,j}}}
 =\frac{1}{2ap_{a,j-1}}+\hsparen{p_{a,j}-1}\log_2\hsparen{2q_a}\ge\frac1{4a}-\frac1{16a}\ge\frac1{8a}\dott
\end{equation}}
\argument{
 \cref{lem:sample:mean.eq:sample:mean} in \cref{lem:sample:mean} (applied for every $\iota\in\N$, $m\in\N_0$, $f\in\hsset{0,1}$ with
 $\hsparen{\Omega,\mathcal S,\Prob}\curvearrowleft\hsparen{\Omega,\mathcal S,\Prob}$,
 $p\curvearrowleft p_{a,j-1}$, $m\curvearrowleft2^m$, $\hsparen{\mathcal E,\hsinner{\cdot,\cdot}_{\mathcal E},\hsnorm{\cdot}_{\mathcal E}}
 \curvearrowleft\hsparen{\R^{d+1},\hsinner{\cdot,\cdot},\hsabs{\cdot}}$,
 $\hsparen{\mathcal Z_i}_{i\in\hsset{1,2,\ldots,m}}\curvearrowleft
 \hsparen{X_{\iota,f2^m+k}}_{k\in\hsset{1,2,\ldots,2^m}}$ in the notation of \cref{lem:sample:mean});
 \lref{observer-data}; \lref{observer-halves}; \lref{observer-product}; \lref{observer-gap};
}{that for all $\iota\in\N$, $m\in\N_0$, $f\in\hsset{0,1}$ it holds that
\begin{equation}\llabel{observer-input}
 \LpNorm{\mathbf X_{\iota,m,f}-\E\hsbrackets{X_{1,1}}}_{L^{p_{a,j-1}}\hsparen{\Prob;\R^{d+1}}}\le8\hsparen{K_2+1}\exp\hsparen{\lambda T}2^{m/p_{a,j-1}-m}\dott
\end{equation}}
\argument{\lref{module-bounds}; \lref{input-calibration}; \lref{observer-halves}; \lref{observer-differences};
 \lref{observer-product}; \lref{observer-gap}; \lref{observer-input};
 the assumption that $\mathbb F_{i,d,N,b}$ is measurable;
 the fact that for all $\iota,m\in\N$ it holds that $\mathbf X_{\iota,m,0}=\hsparen{\mathbf X_{\iota,m-1,0}+\mathbf X_{\iota,m-1,1}}/2$;
 Fubini's theorem; Jensen's inequality; the triangle inequality;
}{that for all $\iota,m\in\N$, $k\in\N_0$ it holds that
$\LpNorm{U_{\iota,k,0}}_{L^2\hsparen{\Prob;\R^{2d\hsparen{1-b}+1}}}\le K_1$,
$\E\hsbrackets{\Delta_{\iota,m}}=\E\hsbrackets{U_{\iota,m,0}}-\E\hsbrackets{U_{\iota,m-1,0}}$, and
\begin{equation}\llabel{observer-decay}
 \LpNorm{\Delta_{\iota,m}}_{L^{p_{a,j}}\hsparen{\Prob;\R^{2d\hsparen{1-b}+1}}}
 \le\frac{K_0}{2}\LpNorm{\mathbf X_{\iota,m-1,0}-\mathbf X_{\iota,m-1,1}}_{L^{p_{a,j-1}}\hsparen{\Prob;\R^{d+1}}}
 \le\hsparen{\mathfrak C-K_1}2^{m/p_{a,j-1}-m-2}\dott
\end{equation}}
\argument{\cref{set:cost:allocation.level}; \lref{observer-differences}; \lref{observer-product};
 \lref{observer-gap}; \lref{observer-decay}; Fubini's theorem;
}{that for all $\iota\in\N$ it holds that
\begin{equation}\llabel{observer-expectation}
 \textstyle\sum_{m=1}^\infty\E\hsbrackets{\mathbf1_{\hsclosedopen{m,\infty}}\hsparen{\zeta_{a,\iota}^\vartheta}
 \hsparen{q_a}^{-m}\hsabs{\Delta_{\iota,m}}}
 =\sum_{m=1}^\infty\E\hsbrackets{\hsabs{\Delta_{\iota,m}}}\le\frac{\mathfrak C-K_1}{4\hsparen{2^{1-1/p_{a,j-1}}-1}}<\infty
\end{equation}
\begin{equation}\llabel{observer-mean}
 \text{and}\qquad\textstyle\hsabs{\E\hsbrackets{\mathsf S_\iota}}=
 \hsabs[\big]{\sum_{m=0}^\infty\E\hsbrackets{\Delta_{\iota,m}}}
 =\limsup_{k\to\infty}\hsabs{\E\hsbrackets{U_{\iota,k,0}}}\le K_1\dott
\end{equation}}
\argument{
 \cref{lem:sample:geometric-sum.eq:sample:geometric-sum} in \cref{lem:sample:geometric-sum} (applied for every $\iota\in\N$ with
 $\hsparen{\Omega,\mathcal S,\Prob}\curvearrowleft\hsparen{\Omega,\mathcal S,\Prob}$,
 $\hsparen{\mathcal E,\hsinner{\cdot,\cdot}_{\mathcal E},\hsnorm{\cdot}_{\mathcal E}}
 \curvearrowleft\hsparen{\R^{2d\hsparen{1-b}+1},\hsinner{\cdot,\cdot},\hsabs{\cdot}}$, $b\curvearrowleft K_1$, $M\curvearrowleft\hsparen{\mathfrak C-K_1}/4$,
 $p\curvearrowleft p_{a,j}$, $q\curvearrowleft q_a$, $\nu\curvearrowleft1-1/p_{a,j-1}$,
 $\hsparen{V_\ell}_{\ell\in\N_0}\curvearrowleft\hsparen{\Delta_{\iota,m}}_{m\in\N_0}$,
 $\mathcal J\curvearrowleft\zeta_{a,\iota}^\vartheta$ in the notation of \cref{lem:sample:geometric-sum});
 \cref{set:cost:allocation.level}; \lref{input-calibration};
 \lref{observer-halves}; \lref{observer-differences}; \lref{observer-product}; \lref{observer-gap}; \lref{observer-decay};
}{that for all $\iota\in\N$ it holds that
\begin{equation}\llabel{observer-replica}
 \begin{split}
 &\LpNorm{\mathsf S_\iota}_{L^{p_{a,j}}\hsparen{\Prob;\R^{2d\hsparen{1-b}+1}}}\\
 &\quad\le\max\hsset[\Bigg]{K_1,\frac{\mathfrak C-K_1}{4\hsparen{1-q_a2^{1-1/p_{a,j-1}}}}}
 \hsparen[\Bigg]{\frac{1-q_a}{1-\hsparen{q_a}^{1-p_{a,j}}2^{p_{a,j}/p_{a,j-1}-p_{a,j}}}}^{1/p_{a,j}}
 \le\mathfrak C\hsparen{16a}^{1/p_{a,j}}\dott
 \end{split}
\end{equation}}
\argument{
 \cref{set:cost:allocation.dyadic-observations}; \cref{set:cost:allocation.observer-average};
 \lref{observer-halves}; \lref{observer-differences}; \lref{observer-gap}; \lref{observer-decay};
 Jensen's inequality;
}{that $\LpNorm{U_{1,0,0}}_{L^{p_{a,j}}\hsparen{\Prob;\R^{2d\hsparen{1-b}+1}}}\le K_1$ and
\begin{equation}\llabel{observer-decomposition}
 \Phi_{\nu,j,b}^\vartheta\hsparen{s,y}
 =\mathbf1_{\hsset{1}}\hsparen{j}U_{1,0,0}
 +\frac{\mathbf1_{\hsparen{1,\infty}}\hsparen{j}}{R_{a,j}}\textstyle\sum_{\iota=1}^{R_{a,j}}\mathsf S_\iota\dott
\end{equation}}
\argument{
 \cref{lem:sample:mean.eq:sample:mean} in \cref{lem:sample:mean} (applied with
 $\hsparen{\Omega,\mathcal S,\Prob}\curvearrowleft\hsparen{\Omega,\mathcal S,\Prob}$,
 $p\curvearrowleft p_{a,j}$, $m\curvearrowleft R_{a,j}$,
 $\hsparen{\mathcal E,\hsinner{\cdot,\cdot}_{\mathcal E},\hsnorm{\cdot}_{\mathcal E}}
 \curvearrowleft\hsparen{\R^{2d\hsparen{1-b}+1},\hsinner{\cdot,\cdot},\hsabs{\cdot}}$, $\hsparen{\mathcal Z_i}_{i\in\hsset{1,2,\ldots,m}}
 \curvearrowleft\hsparen{\mathsf S_\iota}_{\iota\in\hsset{1,2,\ldots,R_{a,j}}}$ in the notation of \cref{lem:sample:mean});
 \cref{set:cost:allocation.replications}; \lref{input-calibration}; \lref{adequate-count}; \lref{observer-data};
 \lref{observer-product}; \lref{observer-gap}; \lref{observer-mean}; \lref{observer-replica}; \lref{observer-decomposition};
 the fact that for all $x\in\hsparen{0,\infty}$ it holds that $x\le\dyadicceil{x}$;
 the fact that $\mathbf1_{\hsparen{1,\infty}}\hsparen{j}\log_8\hsparen{a+1}\hsparen{a/4}^{1/\hsparen{p_{a,j}-1}}\le R_{a,j}$;
 the fact that $64^{1/p_{a,j}}\le16$;
 the fact that $1/p_{a,j}-1\le-1/3$;
 the triangle inequality;
}{that
\begin{equation}\llabel{observer-conclusion}
 \begin{split}
 \LpNorm{\Phi_{\nu,j,b}^\vartheta\hsparen{s,y}}_{L^{p_{a,j}}\hsparen{\Prob;\R^{2d\hsparen{1-b}+1}}}
 &\le K_1+2\mathfrak C\mathbf1_{\hsparen{1,\infty}}\hsparen{j}
 \hsparen[\Big]{\frac{16a}{\hsparen{R_{a,j}}^{p_{a,j}-1}}}^{1/p_{a,j}}\\
 &\le K_1+32\mathfrak C\hsbrackets{\log_8\hsparen{a+1}}^{-1/3}\le2K_1\dott
 \end{split}
\end{equation}}
\argument{\lref{observer-data}; \lref{observer-conclusion};}{\lref{observer-claim}\dott}
In the following for every $\nu=\hsparen{i,d,N,a}\in I\times\N^3$, $j\in\hsset{1,2,\ldots,a}$, $\vartheta\in\Theta$ let
$\mathsf z_{\nu,j}^\vartheta\colon\hsbrackets{0,T}\times\R^d\times\Omega\to\R^{d+1}$ satisfy for all
$s\in\hsbrackets{0,T}$, $y\in\R^d$, $h\in\hsparen{\R^d}^\Omega$, $v\in\hsparen{\R^{d+1}}^\Omega$,
$w=\hsparen{w_1,w_2}\in\hsparen{\R\times\R^d}^\Omega$ with
$h\mathbin{\tupleconcat}v=\Phi_{\nu,j,0}^\vartheta\hsparen{s,y}$ and
$w=Z_{\nu,j-1}^{\vartheta\mathbin{\tupleconcat}\hsparen{2}}\hsparen{s,y,h}$ that
\begin{equation}\llabel{source-fields}
 \mathsf z_{\nu,j}^\vartheta\hsparen{s,y}
 =\sqrt s\,v+\hsparen{\hsparen{1-\chi_{i,1}}w_1,w_2}\ifnocf.
\end{equation}
\cfload[.]
\startnewargseq
\argument{
 \cref{set:analytic:seeds.extensions}; \cref{set:cost:allocation.seed-row}; \cref{set:cost:allocation.time-fraction};
 \lref{joint-variables}; \lref{shift-laws}; \lref{subtree-laws}; \lref{source-fields};
 the assumption that $\xi_{k,b}^\eta$, $\hsparen{\eta,k,b}\in\Theta\times\N\times\hsset{0,1}$, are independent;
 the assumption that for all $\vartheta\in\Theta$, $k\in\N$ it holds that
 $\hsparen{\xi_{k,0}^\vartheta}_*\hsparen{\Prob}=\mathcal N\hsparen{0,1}$;
 the fact that for all $\vartheta\in\Theta$ it holds that
 $\vartheta\notin\mathfrak T_{\vartheta\mathbin{\tupleconcat}\hsparen{1}}\cup
 \mathfrak T_{\vartheta\mathbin{\tupleconcat}\hsparen{2}}$ and
 $\mathfrak T_{\vartheta\mathbin{\tupleconcat}\hsparen{1}}\cap\mathfrak T_{\vartheta\mathbin{\tupleconcat}\hsparen{2}}=\varnothing$;
}{that for all $\nu=\hsparen{i,d,N,a}\in I\times\N^3$, $j\in\hsset{1,2,\ldots,a}$, $\vartheta\in\Theta$,
$D\in\mathcal B\hsparen{\R^{d+1}}$ it holds that
$\hsparen{\mathsf z_{\nu,j}^\vartheta}^{-1}\hsparen{D}\in\mathcal B\hsparen{\hsbrackets{0,T}\times\R^d}\otimes
\sigma\hsparen{\Xi\hsparen{\vartheta\mathbin{\tupleconcat}\hsparen{1}},\Xi\hsparen{\vartheta\mathbin{\tupleconcat}\hsparen{2}}}$ and
\begin{equation}\llabel{source-laws}
 \begin{split}
 &\hsparen[\big]{V^\vartheta,\hsparen{\xi_{3,0}^\vartheta,\xi_{4,0}^\vartheta,\ldots,\xi_{d+2,0}^\vartheta},
 \Xi\hsparen{\vartheta\mathbin{\tupleconcat}\hsparen{1}},
 \Xi\hsparen{\vartheta\mathbin{\tupleconcat}\hsparen{2}}}_*\hsparen{\Prob}\\
 &\qquad=\operatorname{Beta}\hsparen[\big]{\textstyle\frac12,\frac12}
 \otimes\mathcal N\hsparen{0,\operatorname{Id}_{\R^d}}\otimes\hsparen[\big]{\hsparen{\Xi\hsparen{\vartheta}}_*\hsparen{\Prob}}^{\otimes2}\dott
 \end{split}
\end{equation}}
We claim that for all $j\in\N_0$, $\nu=\hsparen{i,d,N,a}\in I\times\N^3$, $\vartheta\in\Theta$,
$t\in\hsbrackets{0,T}$, $x,e\in\R^d$ with $a\ge\mathfrak a$ and $j\le a$ it holds that
$\LpNorm{Y_{\nu,j}^\vartheta\hsparen{t,x}}_{L^{p_{a,j}}\hsparen{\Prob;\R^{d+1}}}\le4\hsparen{K_2+1}\exp\hsparen{\lambda t}$ and
\begin{equation}\llabel{uniform-envelope}
 \LpNorm{Z_{\nu,j}^\vartheta\hsparen{t,x,e}}_{L^{p_{a,j}}\hsparen{\Prob;\R^{d+1}}}\le4\hsparen{K_2+1}\exp\hsparen{\lambda t}\hsabs{e}\ifnocf.
\end{equation}
\cfload[.]
We now prove \lref{uniform-envelope} by induction on $j\in\N_0$.
For the base case $j=0$:
\startnewargseq
\argument{\cref{set:cost:allocation.initial-entries}; \lref{input-calibration};
}{that for all $\nu=\hsparen{i,d,N,a}\in I\times\N^3$, $\vartheta\in\Theta$, $t\in\hsbrackets{0,T}$, $x,e\in\R^d$ it holds that
\begin{equation}\llabel{uniform-base}
 \LpNorm{Y_{\nu,0}^\vartheta\hsparen{t,x}}_{L^2\hsparen{\Prob;\R^{d+1}}}
 =\LpNorm{Z_{\nu,0}^\vartheta\hsparen{t,x,e}}_{L^2\hsparen{\Prob;\R^{d+1}}}=0\dott
\end{equation}}
This proves \lref{uniform-envelope} in the base case $j=0$.
For the induction step we assume that there exists $\ell\in\N_0$ which satisfies for all
$\nu=\hsparen{i,d,N,a}\in I\times\N^3$, $\vartheta\in\Theta$, $t\in\hsbrackets{0,T}$, $x,e\in\R^d$ with $a\ge\mathfrak a$ and $\ell\le a$ that
$\LpNorm{Y_{\nu,\ell}^\vartheta\hsparen{t,x}}_{L^{p_{a,\ell}}\hsparen{\Prob;\R^{d+1}}}\le4\hsparen{K_2+1}\exp\hsparen{\lambda t}$ and
\begin{equation}\llabel{uniform-hypothesis}
 \LpNorm{Z_{\nu,\ell}^\vartheta\hsparen{t,x,e}}_{L^{p_{a,\ell}}\hsparen{\Prob;\R^{d+1}}}\le4\hsparen{K_2+1}\exp\hsparen{\lambda t}\hsabs{e}\ifnocf.
\end{equation}
\cfload[.]
\startnewargseq
\argument{\lref{input-calibration}; \lref{observer-claim}; \lref{uniform-hypothesis};
}{that for all $\nu=\hsparen{i,d,N,a}\in I\times\N^3$, $b\in\hsset{0,1}$, $\vartheta\in\Theta$, $s\in\hsbrackets{0,T}$, $y\in\R^d$
with $a\ge\mathfrak a$ and $\ell<a$ it holds that
\begin{equation}\llabel{successor-observer}
 \LpNorm{\Phi_{\nu,\ell+1,b}^\vartheta\hsparen{s,y}}_{L^{p_{a,\ell+1}}\hsparen{\Prob;\R^{2d\hsparen{1-b}+1}}}\le2K_1\dott
\end{equation}}
\argument{\lref{input-calibration}; \lref{joint-variables}; \lref{subtree-laws}; \lref{source-fields}; \lref{source-laws};
 \lref{uniform-hypothesis}; \lref{successor-observer};
 the assumption that for all $i\in I$ it holds that $\chi_{i,1}\in\hsset{0,1}$;
 the fact that for all $i\in I$, $d\in\N$, $w=\hsparen{w_1,w_2}\in\R\times\R^d$ it holds that
 $\hsabs{\hsparen{\hsparen{1-\chi_{i,1}}w_1,w_2}}\le\hsabs{w}$;
 Fubini's theorem; Jensen's inequality; Minkowski's inequality;
}{that for all $\nu=\hsparen{i,d,N,a}\in I\times\N^3$, $\vartheta\in\Theta$, $s\in\hsbrackets{0,T}$, $y\in\R^d$,
$h\in\hsparen{\R^d}^\Omega$, $v\in\hsparen{\R^{d+1}}^\Omega$ with $a\ge\mathfrak a$, $\ell<a$,
and $h\mathbin{\tupleconcat}v=\Phi_{\nu,\ell+1,0}^\vartheta\hsparen{s,y}$ it holds that
\begin{equation}\llabel{direction-integral}
 \begin{split}
 &\E\hsbrackets{\hsabs{Z_{\nu,\ell}^{\vartheta\mathbin{\tupleconcat}\hsparen{2}}\hsparen{s,y,h}}^{p_{a,\ell+1}}}
 =\int_{\R^d}\E\hsbrackets{\hsabs{Z_{\nu,\ell}^{\vartheta\mathbin{\tupleconcat}\hsparen{2}}\hsparen{s,y,e}}^{p_{a,\ell+1}}}\,h_*\hsparen{\Prob}\hsparen{\dd e}\\
 &\quad\le\hsbrackets{4\hsparen{K_2+1}\exp\hsparen{\lambda s}}^{p_{a,\ell+1}}\E\hsbrackets{\hsabs{h}^{p_{a,\ell+1}}}
 \le\hsbrackets{8K_1\hsparen{K_2+1}\exp\hsparen{\lambda s}}^{p_{a,\ell+1}}
 \end{split}
\end{equation}
\begin{equation}\llabel{source-envelope}
 \text{and}\qquad\LpNorm{\mathsf z_{\nu,\ell+1}^\vartheta\hsparen{s,y}}_{L^{p_{a,\ell+1}}\hsparen{\Prob;\R^{d+1}}}
 \le2K_1\hsbrackets{\sqrt s+4\hsparen{K_2+1}\exp\hsparen{\lambda s}}\le16K_1\hsparen{K_2+1}\exp\hsparen{\lambda s}\dott
\end{equation}}
\argument{
 \cref{lem:rec:arcsine.eq:rec:laplace} in \cref{lem:rec:arcsine} (applied for every $\vartheta\in\Theta$, $t\in\hsbrackets{0,T}$ with
 $\hsparen{\Omega,\mathcal F,\Prob}\curvearrowleft\hsparen{\Omega,\mathcal S,\Prob}$, $V\curvearrowleft V^\vartheta$, $a\curvearrowleft\lambda t$
 in the notation of \cref{lem:rec:arcsine});
 \cref{set:cost:allocation.seed-row};
 \lref{input-calibration}; \lref{source-laws};
 the assumption that $I\ne\varnothing$;
}{that for all $d\in\N$, $\vartheta\in\Theta$, $t\in\hsbrackets{0,T}$,
$e=\hsparen{e_1,\ldots,e_d}\in\R^d$ it holds that
\begin{equation}\llabel{weighted-direction}
 \begin{split}
 t\E\hsbrackets{\exp\hsparen{-2\lambda t\hsparen{1-V^\vartheta}}\hsabs[\Big]{\textstyle\sum_{k=1}^de_k\xi_{k+2,0}^\vartheta}^2}
 &=t\hsabs{e}^2\E\hsbrackets{\exp\hsparen{-2\lambda t\hsparen{1-V^\vartheta}}}\\
 &\le3t\hsparen{1+\lambda t}^{-1/2}\hsabs{e}^2
 \le3\hsparen[\Big]{\frac T\lambda}^{1/2}\hsabs{e}^2\dott
 \end{split}
\end{equation}}
\argument{
 \cref{set:cost:allocation.seed-row};
 \cref{set:cost:allocation.initial-entries}; \cref{set:cost:allocation.sample-point};
 \cref{set:cost:allocation.combined-source}; \cref{set:cost:allocation.state};
 \cref{set:cost:allocation.mark}; \lref{module-bounds}; \lref{input-calibration};
 \lref{seed-shifts}; \lref{shift-laws}; \lref{source-fields}; \lref{source-laws}; \lref{successor-observer};
 \lref{source-envelope}; \lref{weighted-direction};
 the assumption that for all $i\in I$ it holds that $\chi_{i,2}\in\hsset{0,1}$;
 the assumption that for all $i\in I$, $d,N\in\N$ it holds that $\phi_{i,d,N}$ and $\varphi_{i,d,N}$ are measurable;
 the fact that for all $r\in\hsclosedopen{0,\infty}$ it holds that $r\exp\hsparen{-\lambda r}\le\lambda^{-1}$
 and $\sqrt r \exp\hsparen{-\lambda r}\le\lambda^{-1/2}$;
 Fubini's theorem; Jensen's inequality; Minkowski's inequality;
}{that for all $\nu=\hsparen{i,d,N,a}\in I\times\N^3$, $\vartheta\in\Theta$, $t\in\hsbrackets{0,T}$, $x\in\R^d$, $e=\hsparen{e_1,\ldots,e_d}\in\R^d$
with $a\ge\mathfrak a$ and $\ell<a$ it holds that
\begin{equation}\llabel{state-successor}
 \begin{split}
 &\exp\hsparen{-\lambda t}\LpNorm{Y_{\nu,\ell+1}^\vartheta\hsparen{t,x}}_{L^{p_{a,\ell+1}}\hsparen{\Prob;\R^{d+1}}}\\
 &\quad\le K_2+\max\hsset[\Big]{2K_1t\exp\hsparen{-\lambda t},
 16\pi K_1\hsparen{K_2+1}\hsparen[\big]{\sup\nolimits_{r\in\hsbrackets{0,t}}\hsbrackets{\sqrt r\exp\hsparen{-\lambda r}}}}\\
 &\quad\le K_2+\max\hsset[\bigg]{\frac{2K_1}\lambda,\frac{16\pi K_1\hsparen{K_2+1}}{\sqrt\lambda}}\le4\hsparen{K_2+1}
 \end{split}
\end{equation}
\begin{equation}\llabel{mark-successor}
 \begin{split}
 &\text{and}\qquad\exp\hsparen{-\lambda t}\LpNorm{Z_{\nu,\ell+1}^\vartheta\hsparen{t,x,e}}_{L^{p_{a,\ell+1}}\hsparen{\Prob;\R^{d+1}}}\\
 &\quad\le2^{-1/2}K_2\hsabs{e}+8\sqrt{2t}\pi K_1\hsparen{K_2+1}
 \LpNorm[\Big]{\exp\hsparen{-\lambda t\hsparen{1-V^\vartheta}}\textstyle\sum_{k=1}^de_k\xi_{k+2,0}^\vartheta}_{L^2\hsparen{\Prob;\R}}\\
 &\quad\le\hsbrackets[\bigg]{2^{-1/2}K_2+8\sqrt6\pi K_1\hsparen{K_2+1}\hsparen[\Big]{\frac T\lambda}^{1/4}}\hsabs{e}
 \le4\hsparen{K_2+1}\hsabs{e}\dott
 \end{split}
\end{equation}}
\argument{\lref{uniform-base}; \lref{state-successor}; \lref{mark-successor}; induction;}{\lref{uniform-envelope}\dott}

\startnewargseq
\argument{
 \cref{set:cost:allocation.sample-point}; \cref{set:cost:allocation.terminal-source};
 \lref{input-calibration}; \lref{adequate-count}; \lref{subtree-laws}; \lref{observer-claim};
 \lref{source-laws}; \lref{uniform-envelope};
 the assumption that for all $i\in I$ it holds that $\chi_{i,3}\in\hsset{0,1}$;
 the fact that for all $a\in\N$, $s\in\hsbrackets{0,T}$ it holds that $p_{a,a}=3/2$ and $\sqrt{s\hsparen{T-s}}\le T/2$;
 Fubini's theorem;
}{that for all $\nu=\hsparen{i,d,N,a}\in I\times\N^3$, $\vartheta\in\Theta$, $x\in\R^d$ with $a\ge\mathfrak a$ it holds that
\begin{equation}\llabel{source-moments}
 \LpNorm{\mathbf J_\nu^\vartheta\hsparen{T,x}}_{L^{3/2}\hsparen{\Prob;\R}}
 \le\frac{\pi T}{2}\hsparen[\Big]{\sup_{s\in\hsbrackets{0,T},\,y\in\R^d}\LpNorm{\Phi_{\nu,a,1}^\vartheta\hsparen{s,y}}_{L^{3/2}\hsparen{\Prob;\R}}}
 \le\pi TK_1\dott
\end{equation}}
\argument{
 \cref{set:analytic:seeds.extensions};
 \cref{set:cost:allocation.seed-row};
 \cref{set:cost:allocation.level};
 \lref{joint-variables}; \lref{shift-laws}; \lref{subtree-laws};
 the assumption that $I\ne\varnothing$;
 the assumption that $\xi_{r,b}^{\eta}$, $\hsparen{\eta,r,b}\in\Theta\times\N\times\hsset{0,1}$, are independent;
 the fact that for all $\vartheta\in\Theta$, $\iota,k\in\N$ it holds that
 $\vartheta\mathbin{\tupleconcat}\hsparen{1,\iota,0}\notin
 \mathfrak T_{\vartheta\mathbin{\tupleconcat}\hsparen{1,\iota,2,k}}$;
}{that for all $a,\iota,k\in\N$, $j\in\hsset{1,2,\ldots,a}$, $\vartheta\in\Theta$ it holds that
\begin{equation}\llabel{tree-laws}
 \E\hsbrackets{\mathbf1_{\hsclosedopen{k,\infty}}\hsparen{2^{\zeta_{a,\iota}^\vartheta}}\mathcal W_{a,j}^{\vartheta\mathbin{\tupleconcat}\hsparen{1,\iota,2,k}}}
 =\Prob\hsparen{2^{\zeta_{a,\iota}^\vartheta}\ge k}\E\hsbrackets{\mathcal W_{a,j}^{\vartheta}}\dott
\end{equation}}
\argument{
 \cref{set:cost:allocation.eq:cost:clock-inner};
 \cref{set:cost:allocation.level};
 Tonelli's theorem;
}{that for all $a,\iota\in\N$, $\vartheta\in\Theta$ it holds that
\begin{equation}\llabel{level-moment}
 \textstyle\sum_{k=1}^\infty\Prob\hsparen{2^{\zeta_{a,\iota}^\vartheta}\ge k}
 =\E\hsbrackets{2^{\zeta_{a,\iota}^\vartheta}}
 =\sum_{\ell=0}^\infty\hsparen{1-q_a}\hsparen{2q_a}^\ell
 =\frac{1-q_a}{1-2q_a}=16a+\frac12\dott
\end{equation}}
\argument{
 \cref{set:cost:allocation.tree-count};
 \lref{joint-variables}; \lref{subtree-laws};
 \lref{tree-laws};
 \lref{level-moment};
 the assumption that $I\ne\varnothing$;
 Tonelli's theorem;
}{that for all $a\in\N$, $j\in\N\cap\hsopenclosed{1,a}$, $\vartheta\in\Theta$ it holds that
\begin{equation}\llabel{tree-recurrence}
 \begin{split}
 1+\E\hsbrackets{\mathcal W_{a,j}^\vartheta}
 &\le2+\hsbrackets[\Big]{1+
 \textstyle\sum_{\iota=1}^{R_{a,j}}\sum_{k=1}^\infty\Prob\hsparen{2^{\zeta_{a,\iota}^\vartheta}\ge k}}
 \E\hsbrackets{\mathcal W_{a,j-1}^\vartheta}\\
 &\le\hsbrackets[\Big]{1+\hsparen[\Big]{16a+\frac12}R_{a,j}}
 \hsparen[\big]{1+\E\hsbrackets{\mathcal W_{a,j-1}^\vartheta}}\dott
 \end{split}
\end{equation}}
\argument{
 \cref{set:cost:allocation.eq:cost:clock-inner};
 \cref{set:cost:allocation.tree-count};
 \lref{tree-recurrence};
}{that for all $a\in\N$, $\vartheta\in\Theta$ it holds that
\begin{equation}\llabel{root-bound}
 1+\E\hsbrackets{\mathcal W_{a,a}^\vartheta}
 \le\hsbrackets[\bigg]{\textstyle\prod_{j=2}^a\hsbrackets[\Big]{1+\hsparen[\big]{16a+\frac12}R_{a,j}}}
 \hsparen{1+\E\hsbrackets{\mathcal W_{a,1}^\vartheta}}=2P_a\dott
\end{equation}}
\argument{
 \cref{set:cost:allocation.replications};
 the fact that for all $a\in\N$ it holds that $\max\hsset{3,\hsceil{\log_2\hsparen{a+1}}}/3\le1+\log_8\hsparen{a+1}$;
 the fact that for all $x\in\hsparen{0,\infty}$ it holds that
 $\dyadicceil{x}\le\max\hsset{1,2x}$;
}{that for all $a\in\N$, $j\in\N\cap\hsopenclosed{1,a}$ it holds that
$R_{a,j}\le2\hsbrackets{1+\log_8\hsparen{a+1}}a^{2a/\hsparen{2a-j}}$ and
\begin{equation}\llabel{replication-growth}
 1+\hsparen[\Big]{16a+\frac12}R_{a,j}
 \le34\hsbrackets{1+\log_8\hsparen{a+1}}a^{\hsparen{4a-j}/\hsparen{2a-j}}\dott
\end{equation}}
\argument{
 \cref{set:cost:allocation.eq:cost:clock-inner};
 \lref{replication-growth};
}{that for all $a\in\N\cap\hsparen{1,\infty}$ it holds that
\begin{equation}\llabel{product-growth}
 \frac{\ln P_a}{a\ln a}
 \le\frac{\ln\hsparen[\big]{34\hsbrackets{1+\log_8\hsparen{a+1}}}}{\ln a}+\frac1a\sum_{j=2}^a\frac{4a-j}{2a-j}\dott
\end{equation}}
\argument{
 \lref{product-growth};
 the fact that for all $a\in\N$ with $a\ge\mathfrak a$ it holds that
 $\mathfrak e_a=K_4\hsparen{K_5}^a\hsbrackets{\Gamma\hsparen{1+0.5a}}^{-1}$;
 the fact that $\limsup_{a\to\infty}\hsabs{\hsparen{a+1}\ln\hsparen{a+1}\hsbrackets{a\ln a}^{-1}-1}=0$;
 Stirling's formula;
}{that
\begin{equation}\llabel{growth-rates}
 \limsup_{a\to\infty}\frac{\ln P_{a+1}}{a\ln a}
 \le\int_0^1\frac{4-x}{2-x}\dd x=1+2\ln2
 \qquad\text{and}\qquad
 \limsup_{a\to\infty}\frac{\ln \mathfrak e_a}{a\ln a}=-\frac12\dott
\end{equation}}
\argument{
 \lref{growth-rates};
}{that
\begin{equation}\llabel{decay-rate}
 \limsup_{a\to\infty}
 \frac{\ln\hsparen[\big]{\mathfrak e_a\max\hsset{4^{a/3},\hsparen{P_{a+1}}^{1/5}}}}{a\ln a}
 \le-\frac12+\frac{1+2\ln2}{5}<0\dott
\end{equation}}
\argument{
 \cref{set:cost:allocation.eq:cost:clock-outer};
 \cref{set:cost:allocation.eq:cost:clock-depth};
 the fact that $125000\ge2^{10}$;
}{that for all $N\in\N$ it holds that
\begin{equation}\llabel{depth-test}
 4^{5N/3}\le\mathbf1_{\hsset{N}}\hsparen{\delta_N}4^{5N/3}
 +\mathbf1_{\hsparen{0,N}}\hsparen{\delta_N}\frac{M_N^3}{M_N^4}
 \le\max\hsset{4^{5\delta_N/3},P_{\delta_N+1}}\dott
\end{equation}}
\argument{
 \lref{decay-rate}; \lref{depth-test};
}{that for all $N\in\N$ it holds that
\begin{equation}\llabel{picard-error}
 4^{N/3}\mathfrak e_{\delta_N}
 \le\sup_{a\in\N}\hsbrackets[\big]{\mathfrak e_a\max\hsset{4^{a/3},\hsparen{P_{a+1}}^{1/5}}}
 <\infty\dott
\end{equation}}
\argument{
 \cref{set:cost:allocation.root-trace};
 \cref{set:cost:allocation.full-charge};
 \lref{root-bound};
}{that for all $i\in I$, $d,N\in\N$, $\iota\in\hsset{1,2,3}$, $x\in\R^d$ it holds that
\begin{equation}\llabel{uncapped-work}
 \E\hsbrackets{\mathcal L_{i,d,N,\iota}\hsparen{x}}
 \le M_N^1+c_1\hsparen{d+1}^n\textstyle\sum_{k=1}^{M_N^1}\E\hsbrackets{\mathcal W_{\delta_N,\delta_N}^{\hsparen{1,\iota,k}}}
 \le M_N^1\hsbrackets{1+2c_1\hsparen{d+1}^nP_{\delta_N}}\dott
\end{equation}}
\argument{
 \cref{set:cost:allocation.eq:cost:clock-outer};
 \cref{set:cost:allocation.eq:cost:clock-inner};
 \cref{set:cost:allocation.eq:cost:clock-depth};
 \lref{uncapped-work};
 the fact that for all $N\in\N$ it holds that $\hsfloor{2\max\hsset{0,N-3}/3}\ge2N/3-3$;
 Markov's inequality;
}{that for all $i\in I$, $d,N\in\N$, $\iota\in\hsset{1,2,3}$, $x\in\R^d$ it holds that
\begin{equation}\llabel{cap-probability}
 \Prob\hsparen{\mathcal L_{i,d,N,\iota}\hsparen{x}>Q_{d,N}}
 \le\frac{\hsparen{1+2c_1}P_{\delta_N}}{M_N^3}
 \le\frac{1+2c_1}{M_N^4}\le8\hsparen{1+2c_1}4^{-N/3}\dott
\end{equation}}
In the following for every $i\in I$, $d,N\in\N$, $x\in\R^d$, $\iota\in\hsset{1,2,3}$ let
$\mathsf E_{i,d,N,x,\iota}=\hsset{\omega\in\Omega\colon\mathcal L_{i,d,N,\iota}\hsparen{x,\omega}>Q_{d,N}}$,
$\mathsf V_{i,d,N,x,\iota}=\hsparen{M_N^1}^{-1}\sum_{k=1}^{M_N^1}\mathbf J_{\hsparen{i,d,N,\delta_N}}^{\hsparen{1,\iota,k}}\hsparen{T,x}$,
$\mathsf B_{i,d,N,x,\iota}=\hsparen{\mathsf V_{i,d,N,x,\iota},\mathbf1_{\mathsf E_{i,d,N,x,\iota}}}$
and for every $i\in I$, $d,N\in\N$, $x\in\R^d$ let
$\mathsf M_{i,d,N,x}=\clip_{-A,A}\hsparen[\big]{\operatorname*{median}\nolimits_{\iota\in\hsset{1,2,3}}
 \hsparen{\mathsf V_{i,d,N,x,\iota}\mathbf1_{\Omega\backslash\mathsf E_{i,d,N,x,\iota}}}}$ \cfload.
\startnewargseq
\argument{
 \cref{set:analytic:seeds.extensions}; \cref{set:cost:allocation.seed-row}; \cref{set:cost:allocation.full-charge};
 \lref{seed-shifts}; \lref{joint-variables}; \lref{shift-laws}; \lref{subtree-laws};
 the assumption that for all $i\in I$, $d,N\in\N$ it holds that $\psi_{i,d,N}$ is measurable;
 the assumption that $\xi_{k,b}^\vartheta$, $\hsparen{\vartheta,k,b}\in\Theta\times\N\times\hsset{0,1}$, are independent;
 the fact that for all $\iota,j,k,l\in\N$ with $\hsparen{\iota,k}\ne\hsparen{j,l}$ it holds that
 $\mathfrak T_{\hsparen{1,\iota,k}}\cap\mathfrak T_{\hsparen{1,j,l}}=\varnothing$;
 the fact that for all $\iota,j\in\hsset{1,2,3}$ with $\iota\ne j$ it holds that
 $\mathfrak T_{\hsparen{1,\iota}}\cap\mathfrak T_{\hsparen{1,j}}=\varnothing$;
}{that for all $i\in I$, $d,N\in\N$, $x\in\R^d$, $\iota\in\hsset{1,2,3}$ it holds that
\begin{equation}\llabel{heat-law}
 \hsparen{\psi_{i,d,N}\hsparen{T,x,\boldsymbol\xi^{\hsparen{2,1}}},
 \psi_{i,d,N}\hsparen{T,x,\boldsymbol\xi^{\hsparen{2,2}}},\ldots}_*\hsparen{\Prob}
 =\hsparen[\big]{\hsparen{\psi_{i,d,N}\hsparen{T,x,\boldsymbol\xi^{\hsparen{0,0}}}}_*\hsparen{\Prob}}^{\otimes\N},
\end{equation}
\begin{equation}\llabel{root-law}
 \hsparen{\mathbf J_{\hsparen{i,d,N,\delta_N}}^{\hsparen{1,\iota,1}}\hsparen{T,x},
 \mathbf J_{\hsparen{i,d,N,\delta_N}}^{\hsparen{1,\iota,2}}\hsparen{T,x},\ldots}_*\hsparen{\Prob}
 =\hsparen[\big]{\hsparen{\mathbf J_{\hsparen{i,d,N,\delta_N}}^{\hsparen{0}}\hsparen{T,x}}_*\hsparen{\Prob}}^{\otimes\N},
\end{equation}
\begin{equation}\llabel{block-laws}
 \text{and}\qquad
 \hsparen{\mathsf B_{i,d,N,x,1},\mathsf B_{i,d,N,x,2},\mathsf B_{i,d,N,x,3}}_*\hsparen{\Prob}
 =\bigotimes_{j=1}^3\hsparen{\mathsf B_{i,d,N,x,j}}_*\hsparen{\Prob}\dott
\end{equation}}
\argument{
 \cref{set:cost:allocation.eq:cost:clock-outer}; \lref{module-bias}; \lref{heat-law};
 Bienaym\'e's identity;
}{that for all $i\in I$, $d,N\in\N$, $x\in\R^d$ it holds that
\begin{equation}\llabel{heat-error}
 \textstyle\LpNorm[\Big]{\E\hsbrackets{\psi_{i,d,N}\hsparen{T,x,\boldsymbol\xi^{\hsparen{0,0}}}}-\frac1{M_N^2}\sum_{k=1}^{M_N^2}\psi_{i,d,N}\hsparen{T,x,\boldsymbol\xi^{\hsparen{2,k}}}}_{L^2\hsparen{\Prob;\R}}
 \le\frac{K_3}{2^{N+3}}\dott
\end{equation}}
\argument{
 \cref{lem:sample:mean.eq:sample:mean} in \cref{lem:sample:mean} (applied for every $i\in I$,
 $d\in\N$, $N\in\hsset{r\in\N\colon\delta_r\ge\mathfrak a}$, $x\in\R^d$, $\iota\in\hsset{1,2,3}$ with
 $\hsparen{\Omega,\mathcal S,\Prob}\curvearrowleft\hsparen{\Omega,\mathcal S,\Prob}$,
 $p\curvearrowleft3/2$, $m\curvearrowleft M_N^1$, $\hsparen{\mathcal E,\hsinner{\cdot,\cdot}_{\mathcal E},\hsnorm{\cdot}_{\mathcal E}}
 \curvearrowleft\hsparen{\R,\hsinner{\cdot,\cdot},\hsabs{\cdot}}$,
 $\hsparen{\mathcal Z_i}_{i\in\hsset{1,2,\ldots,m}}\curvearrowleft
 \hsparen{\mathbf J_{\hsparen{i,d,N,\delta_N}}^{\hsparen{1,\iota,k}}\hsparen{T,x}}_{k\in\hsset{1,2,\ldots,M_N^1}}$ in the notation of \cref{lem:sample:mean});
 \cref{set:cost:allocation.eq:cost:clock-outer}; \lref{source-moments}; \lref{root-law};
}{that for all $i\in I$, $d,N\in\N$, $x\in\R^d$, $\iota\in\hsset{1,2,3}$ with $\delta_N\ge\mathfrak a$ it holds that
\begin{equation}\llabel{uncapped-error}
 \LpNorm{\mathsf V_{i,d,N,x,\iota}-\E\hsbrackets{\mathbf J_{\hsparen{i,d,N,\delta_N}}^{\hsparen{0}}\hsparen{T,x}}}_{L^{3/2}\hsparen{\Prob;\R}}
 \le2\hsparen{M_N^1}^{-1/3}\pi TK_1=2\pi TK_1\,4^{-N/3}\dott
\end{equation}}
\argument{
 \cref{lem:cost:three-blocks.eq:cost:three-blocks} in \cref{lem:cost:three-blocks} (applied for every $i\in I$,
 $d\in\N$, $N\in\hsset{r\in\N\colon\delta_r\ge\mathfrak a}$, $x\in\R^d$ with
 $\hsparen{\Omega,\mathcal F,\Prob}\curvearrowleft\hsparen{\Omega,\mathcal S,\Prob}$, $A\curvearrowleft A$, $p\curvearrowleft3/2$,
 $\vartheta\curvearrowleft\E\hsbrackets{\mathbf J_{\hsparen{i,d,N,\delta_N}}^{\hsparen{0}}\hsparen{T,x}}$, $v\curvearrowleft2\pi TK_1\,4^{-N/3}$, $\alpha\curvearrowleft8\hsparen{1+2c_1}4^{-N/3}$,
 $\hsparen{E_i}_{i\in\hsset{1,2,3}}\curvearrowleft\hsparen{\mathsf E_{i,d,N,x,\iota}}_{\iota\in\hsset{1,2,3}}$,
 $\hsparen{V_i}_{i\in\hsset{1,2,3}}\curvearrowleft\hsparen{\mathsf V_{i,d,N,x,\iota}}_{\iota\in\hsset{1,2,3}}$,
 $\hsparen{X_i}_{i\in\hsset{1,2,3}}\curvearrowleft\hsparen{\mathsf V_{i,d,N,x,\iota}\mathbf1_{\Omega\backslash\mathsf E_{i,d,N,x,\iota}}}_{\iota\in\hsset{1,2,3}}$,
 $M\curvearrowleft\mathsf M_{i,d,N,x}$ in the notation of \cref{lem:cost:three-blocks});
 \lref{module-bias}; \lref{cap-probability}; \lref{block-laws}; \lref{uncapped-error};
}{that for all $i\in I$, $d,N\in\N$, $x\in\R^d$ with $\delta_N\ge\mathfrak a$ it holds that
\begin{equation}\llabel{median-error}
 \LpNorm{\mathsf M_{i,d,N,x}-\E\hsbrackets{\mathbf J_{\hsparen{i,d,N,\delta_N}}^{\hsparen{0}}\hsparen{T,x}}}_{L^2\hsparen{\Prob;\R}}
 \le\hsbrackets[\big]{2\hsparen{6^{1/3}}\sqrt3\pi TK_1+16\sqrt6 A\hsparen{1+2c_1}}4^{-N/3}\dott
\end{equation}}
In the following let $\mathfrak c_1,\mathfrak c_2,\mathfrak c_3\in\R$ satisfy
\begin{equation}\llabel{error-constant}
 \mathfrak c_1=\frac{K_3}{8}+K_6+2\hsparen{6^{1/3}}\sqrt3\pi TK_1+16\sqrt6 A\hsparen{1+2c_1}
 +\sup_{m\in\N}\hsbrackets{4^{m/3}\mathfrak e_{\delta_m}},
\end{equation}
\begin{equation}\llabel{work-constants}
 \mathfrak c_2=c_2\kappa!+9\cdot125000+64\hsparen{1+c_1}+19,
 \qquad\text{and}\qquad
 \mathfrak c_3=64\mathfrak c_2\max\hsset{1,\hsparen{\mathfrak c_1}^9}
\end{equation}
and for every $d,N\in\N$ let $\mathbf m_{d,N}=\hsceil{\mathfrak c_2\hsparen{d+1}^n2^{6N}}$ \cfload.
\startnewargseq
\argument{
 \cref{set:cost:allocation.output}; \lref{module-bias}; \lref{program-output}; \lref{picard-error};
 \lref{heat-error}; \lref{median-error}; \lref{error-constant};
 the fact that for all $i\in I$, $d,N\in\N$, $x\in\R^d$ it holds that
 $\hsabs{\mathsf M_{i,d,N,x}-\E\hsbrackets{\mathbf J_{\hsparen{i,d,N,\delta_N}}^{\hsparen{0}}\hsparen{T,x}}}\le2A$ and $2^{-N}\le4^{-N/3}$;
 the assumption that $0<\#I<\infty$;
 Minkowski's inequality;
}{that for all $d,N\in\N$ it holds that
\begin{equation}\llabel{error-estimate}
 \begin{split}
 &\max_{i\in I}\sup_{x\in\R^d}\LpNorm{\mathbf v_{i,d,N}\hsparen{T,x}-u_{i,d}\hsparen{T,x}}_{L^2\hsparen{\Prob;\R}}\\
 &\quad\le\hsparen[\bigg]{\frac{K_3}{8}+K_6}2^{-N}+\mathfrak e_{\delta_N}
 +\hsbrackets[\big]{2\hsparen{6^{1/3}}\sqrt3\pi TK_1+16\sqrt6 A\hsparen{1+2c_1}}4^{-N/3}
 \le \mathfrak c_1\,4^{-N/3}\dott
 \end{split}
\end{equation}}
\argument{
 \cref{set:cost:allocation.program-work}; \lref{program-output};
}{that for all $i\in I$, $d,N\in\N$, $x\in\R^d$, $\omega\in\Omega$ it holds that
\begin{equation}\llabel{capped-work}
 \work\hsparen{\mathcal T_{i,d,N}\hsparen{x,\omega}}
 \le c_2\hsparen{d+1}^n\hsparen{1+N}^{\kappa}
 +9Q_{d,N}+M_N^2\hsbrackets{1+c_1\hsparen{d+1}^n}+19\dott
\end{equation}}
\argument{
 \cref{set:cost:allocation.eq:cost:clock-outer};
 \cref{set:cost:allocation.eq:cost:clock-depth};
 \lref{work-constants}; \lref{capped-work};
 the assumption that $0<\#I<\infty$;
 the fact that for all $N\in\N$ it holds that $\hsparen{1+N}^\kappa\le\kappa!e^{1+N}\le\kappa!2^{6N}$
 and $M_N^1M_N^3\le125000\hsparen{2^{6N}}$;
}{that for all $d,N\in\N$ it holds that
\begin{equation}\llabel{uniform-work}
 \max_{i\in I}\sup_{x\in\R^d,\,\omega\in\Omega}\work\hsparen{\mathcal T_{i,d,N}\hsparen{x,\omega}}
 \le \mathfrak c_2\hsparen{d+1}^n2^{6N}\le\mathbf m_{d,N}\dott
\end{equation}}
\argument{
 \cref{set:cost:work.register-transition}; \cref{set:cost:work.step-recursion};
 \cref{set:cost:work.execution-length}; \cref{set:cost:work.finite-execution}; \cref{set:cost:work.work-trace};
 \cref{set:cost:allocation.eq:cost:clock-outer};
 \cref{set:cost:allocation.seed-addresses}; \cref{set:cost:allocation.root-trace};
 \cref{set:cost:allocation.scalar-reads}; \cref{set:cost:allocation.program-work};
 \lref{program-output}; \lref{uniform-work};
 the assumption that for all $d,N,j\in\N$ it holds that $\#\mathsf{Nodes}_{d,N,j}<\infty$;
 the assumption that for all $\mathbf p\in\mathsf{Procedure}$, $x\in\mathsf{Input}_{\mathbf p}$, $\omega\in\mathsf{Seed}_{\mathbf p}$, $j\in\N_0$
 it holds that $\mathsf{fee}_{\mathbf p}\hsparen{x,\omega,j}\ge0$;
}{that for all $d,N\in\N$ it holds that $1\le\#\mathsf{Addr}_{d,N}<\infty$ and that
for all $i\in I$, $d,N\in\N$, $x\in\R^d$, $\omega\in\Omega$, $j\in\N_0$,
$h=\hsparen{h_0,\ldots,h_j}\in\hsparen{\mathsf{Config}_{i,d,N}}^{j+1}$,
$\gamma\in\mathsf{Addr}_{d,N}\times\hsset{0,1}$ with $j<\mathsf{length}_{\mathfrak A_{i,d,N}}\hsparen{x,\omega}$,
$\forall\,r\in\hsset{0,1,\ldots,j}\colon\mathsf{path}_{\mathfrak A_{i,d,N}}\hsparen{x,\omega,r}=h_r\mathbin{\tupleconcat}\hsparen{\omega}$,
and $\mathsf{Read}_{i,d,N}\hsparen{h_j}=\gamma$ it holds that
\begin{equation}\llabel{draw-count}
 1+\#\hsset{r\in\N_0\cap\hsclosedopen{0,j}\colon\mathsf{Read}_{i,d,N}\hsparen{h_r}=\gamma}
 \le\textstyle\sum\limits_{r=0}^j\mathsf{fee}_{\mathfrak A_{i,d,N}}\hsparen{x,\omega,r}\le\work\hsparen{\mathcal T_{i,d,N}\hsparen{x,\omega}}\le\mathbf m_{d,N}\dott
\end{equation}}
In the following for every $d,N\in\N$ let $\mathfrak r_{d,N}=2\mathbf m_{d,N}\hsparen{\#\mathsf{Addr}_{d,N}}$,
let $\mathfrak s_{d,N}\colon\mathsf{Addr}_{d,N}\times\hsset{0,1}\times\hsset{1,2,\ldots,\mathbf m_{d,N}}
\to\hsset{1,2,\ldots,\mathfrak r_{d,N}}$ be bijective,
let $\boldsymbol\eta_{d,N}=\hsparen{\boldsymbol\eta_{d,N,1},\boldsymbol\eta_{d,N,2},\ldots,\boldsymbol\eta_{d,N,\mathfrak r_{d,N}}}
\colon\Omega\to\R^{\mathfrak r_{d,N}}$ satisfy for all
$\vartheta\in\mathsf{Addr}_{d,N}$, $b\in\hsset{0,1}$, $k\in\hsset{1,2,\ldots,\mathbf m_{d,N}}$ that
\begin{equation}\llabel{seed-enumeration}
 \boldsymbol\eta_{d,N,\mathfrak s_{d,N}\hsparen{\vartheta,b,k}}=\xi_{k,b}^\vartheta,
\end{equation}
and for every $i\in I$ let $\mathcal A_{i,d,N}\colon\N_0\times\R^d\times\R^{\mathfrak r_{d,N}}\to\mathsf{Config}_{i,d,N}$
satisfy for all $j\in\N_0$, $x\in\R^d$, $z=\hsparen{z_1,\ldots,z_{\mathfrak r_{d,N}}}\in\R^{\mathfrak r_{d,N}}$,
$h=\hsparen{h_0,\ldots,h_j}\in\hsparen{\mathsf{Config}_{i,d,N}}^{j+1}$, $t\in\R$
with $\forall\,r\in\hsset{0,1,\ldots,j}\colon h_r=\mathcal A_{i,d,N}\hsparen{r,x,z}$ and
\begin{multline}\llabel{seed-selection}
 t=\textstyle\sum_{\gamma\in\mathsf{Addr}_{d,N}\times\hsset{0,1}}\mathbf1_{\hsset{\gamma}}\hsparen{\mathsf{Read}_{i,d,N}\hsparen{h_j}}
 \sum_{k=1}^{\mathbf m_{d,N}}z_{\mathfrak s_{d,N}\hsparen{\gamma\mathbin{\tupleconcat}\hsparen{k}}}\\
 {}\cdot\mathbf1_{\hsset{k-1}}\hsparen{\#\hsset{r\in\N_0\cap\hsclosedopen{0,j}\colon\mathsf{Read}_{i,d,N}\hsparen{h_r}=\gamma}}
\end{multline}
that $\mathcal A_{i,d,N}\hsparen{0,x,z}
=\hsparen{1,x\mathbin{\tupleconcat}\mathop{\tupleconcat}\nolimits_{r=1}^{\mathsf{Reg}_{\mathfrak A_{i,d,N}}-d}\hsparen{0}}$ and
\begin{equation}\llabel{seed-recursion}
 \mathcal A_{i,d,N}\hsparen{j+1,x,z}=
 \begin{cases}
 h_j&\colon\coord{h_j}{1}=0\\
 \coord{\mathsf{Next}_{i,d,N}\hsparen{h_j,t}}{1}&\colon\coord{h_j}{1}>0\ifnocf.
 \end{cases}
\end{equation}
\cfload[.]
We claim that for all $j\in\N_0$, $i\in I$, $d,N\in\N$, $r\in\hsset{0,1,\ldots,j}$,
$D\in\mathcal B\hsparen{\mathsf{Config}_{i,d,N}}$, $x\in\R^d$, $\omega\in\Omega$ it holds that
$\hsset{\hsparen{y,z}\in\R^d\times\R^{\mathfrak r_{d,N}}\colon \mathcal A_{i,d,N}\hsparen{r,y,z}\in D}\in\mathcal B\hsparen{\R^d\times\R^{\mathfrak r_{d,N}}}$ and
\begin{equation}\llabel{seed-path}
 \mathsf{path}_{\mathfrak A_{i,d,N}}\hsparen{x,\omega,r}
 =\mathcal A_{i,d,N}\hsparen{r,x,\boldsymbol\eta_{d,N}\hsparen{\omega}}\mathbin{\tupleconcat}\hsparen{\omega}\ifnocf.
\end{equation}
\cfload[.]
We now prove \lref{seed-path} by induction on $j\in\N_0$.
For the base case $j=0$:
\startnewargseq
\argument{
 \cref{set:cost:work.input-loading}; \cref{set:cost:work.step-recursion};
 \cref{set:cost:allocation.root-trace}; \lref{seed-recursion};
}{that for all $i\in I$, $d,N\in\N$, $D\in\mathcal B\hsparen{\mathsf{Config}_{i,d,N}}$, $x\in\R^d$, $\omega\in\Omega$ it holds that
$\hsset{\hsparen{y,z}\in\R^d\times\R^{\mathfrak r_{d,N}}\colon \mathcal A_{i,d,N}\hsparen{0,y,z}\in D}\in\mathcal B\hsparen{\R^d\times\R^{\mathfrak r_{d,N}}}$ and
\begin{equation}\llabel{seed-path-base}
 \mathsf{path}_{\mathfrak A_{i,d,N}}\hsparen{x,\omega,0}
 =\mathcal A_{i,d,N}\hsparen{0,x,\boldsymbol\eta_{d,N}\hsparen{\omega}}\mathbin{\tupleconcat}\hsparen{\omega}\dott
\end{equation}}
This proves \lref{seed-path} in the base case $j=0$.
For the induction step we assume that there exists $\ell\in\N_0$ which satisfies for all
$i\in I$, $d,N\in\N$, $r\in\hsset{0,1,\ldots,\ell}$, $D\in\mathcal B\hsparen{\mathsf{Config}_{i,d,N}}$,
$x\in\R^d$, $\omega\in\Omega$ that
$\hsset{\hsparen{y,z}\in\R^d\times\R^{\mathfrak r_{d,N}}\colon \mathcal A_{i,d,N}\hsparen{r,y,z}\in D}\in\mathcal B\hsparen{\R^d\times\R^{\mathfrak r_{d,N}}}$ and
\begin{equation}\llabel{seed-path-hypothesis}
 \mathsf{path}_{\mathfrak A_{i,d,N}}\hsparen{x,\omega,r}
 =\mathcal A_{i,d,N}\hsparen{r,x,\boldsymbol\eta_{d,N}\hsparen{\omega}}\mathbin{\tupleconcat}\hsparen{\omega}\ifnocf.
\end{equation}
\cfload[.]
\startnewargseq
\argument{
 \cref{set:cost:work.register-transition}; \cref{set:cost:work.step-recursion};
 \cref{set:cost:work.execution-length}; \cref{set:cost:allocation.scalar-reads};
 \lref{draw-count}; \lref{seed-enumeration}; \lref{seed-selection}; \lref{seed-recursion}; \lref{seed-path-hypothesis};
 the assumption that for all $\mathbf p\in\mathsf{Procedure}$ it holds that
 $\mathsf{Halt}_{\mathbf p}=\mathsf{State}_{\mathbf p}\cap\hsparen{\hsset{0}\times\R^{\mathsf{Reg}_{\mathbf p}}\times\mathsf{Seed}_{\mathbf p}}$;
 the assumption that for all $\mathbf p\in\mathsf{Procedure}$, $z\in\mathsf{Halt}_{\mathbf p}$ it holds that
 $\mathsf{step}_{\mathbf p}\hsparen{z}=\hsparen{z,0}$;
 the assumption that for all $i\in I$, $d,N\in\N$ it holds that $\mathsf{Read}_{i,d,N}$ and $\mathsf{Next}_{i,d,N}$ are measurable;
}{that for all $i\in I$, $d,N\in\N$, $r\in\hsset{0,1,\ldots,\ell+1}$, $D\in\mathcal B\hsparen{\mathsf{Config}_{i,d,N}}$,
$x\in\R^d$, $\omega\in\Omega$ it holds that
$\hsset{\hsparen{y,z}\in\R^d\times\R^{\mathfrak r_{d,N}}\colon \mathcal A_{i,d,N}\hsparen{r,y,z}\in D}\in\mathcal B\hsparen{\R^d\times\R^{\mathfrak r_{d,N}}}$ and
\begin{equation}\llabel{seed-path-successor}
 \mathsf{path}_{\mathfrak A_{i,d,N}}\hsparen{x,\omega,r}
 =\mathcal A_{i,d,N}\hsparen{r,x,\boldsymbol\eta_{d,N}\hsparen{\omega}}\mathbin{\tupleconcat}\hsparen{\omega}\dott
\end{equation}}
\argument{\lref{seed-path-base}; \lref{seed-path-successor}; induction;}{\lref{seed-path}\dott}

In the following for every $i\in I$, $d,N,m\in\N$ let $\mathbf f_{i,d,N,m}\colon\R^d\times\R^m\to\R$ satisfy for all
$x\in\R^d$, $z\in\R^m$ that
\begin{equation}\llabel{seed-output}
 \mathbf f_{i,d,N,m}\hsparen{x,z}=
 \begin{cases}
 \displaystyle\limsup_{j\to\infty}\hsbrackets[\big]{\mathbf1_{\hsset{0}}\hsparen{\coord{\mathcal A_{i,d,N}\hsparen{j,x,z}}{1}}
 \coord{\coord{\mathcal A_{i,d,N}\hsparen{j,x,z}}{2}}{\coord{\mathsf{Return}_{\mathfrak A_{i,d,N}}}{1}}}&\colon m=\mathfrak r_{d,N}\\
 0&\colon m\ne \mathfrak r_{d,N}\ifnocf.
 \end{cases}
\end{equation}
\cfload[.]
\startnewargseq
\argument{
 \cref{set:cost:work.execution-length}; \cref{set:cost:work.finite-execution};
 \cref{set:cost:allocation.root-trace}; \cref{set:cost:allocation.program-work}; \lref{program-output};
 \lref{seed-enumeration}; \lref{seed-recursion}; \lref{seed-path}; \lref{seed-output};
 the assumption that for all $\mathbf p\in\mathsf{Procedure}$ it holds that
 $\mathsf{Halt}_{\mathbf p}=\mathsf{State}_{\mathbf p}\cap\hsparen{\hsset{0}\times\R^{\mathsf{Reg}_{\mathbf p}}\times\mathsf{Seed}_{\mathbf p}}$;
 the fact that for all $i\in I$, $d,N\in\N$, $\hsparen{x,z}\in\R^d\times\R^{\mathfrak r_{d,N}}$, $r,j\in\N_0$ with $r\le j$ and
 $\coord{\mathcal A_{i,d,N}\hsparen{r,x,z}}{1}=0$ it holds that $\mathcal A_{i,d,N}\hsparen{j,x,z}=\mathcal A_{i,d,N}\hsparen{r,x,z}$;
}{that for all $i\in I$, $d,N,m\in\N$, $D\in\mathcal B\hsparen{\R}$, $t\in\hsbrackets{0,T}$, $x\in\R^d$ it holds that
$\hsparen{\mathbf f_{i,d,N,m}}^{-1}\hsparen{D}\in\mathcal B\hsparen{\R^d\times\R^m}$ and
\begin{equation}\llabel{finite-inputs}
 \mathbf v_{i,d,N}\hsparen{t,x}=\mathbf f_{i,d,N,\mathfrak r_{d,N}}\hsparen{x,\boldsymbol\eta_{d,N}}\dott
\end{equation}}
\argument{
 \lref{draw-count}; \lref{seed-enumeration}; \lref{seed-output}; \lref{finite-inputs};
 the assumption that for all $\vartheta\in\Theta$, $k\in\N$ it holds that
 $\hsparen{\xi_{k,0}^\vartheta}_*\hsparen{\Prob}=\mathcal N\hsparen{0,1}$ and
 $\hsparen{\xi_{k,1}^\vartheta}_*\hsparen{\Prob}=\operatorname{Unif}\hsparen{\hsparen{0,1}}$;
 the fact that for all $D\in\mathcal B\hsparen{\R}$ it holds that
 $\operatorname{Unif}\hsparen{\hsparen{0,1}}\hsparen{D\cap\hsparen{0,1}}=\operatorname{Unif}\hsparen{\hsbrackets{0,1}}\hsparen{D}$;
 the fact that for all $d,N\in\N$ it holds that
 $\Omega\ni\omega\mapsto\mathfrak r_{d,N}\in\N_0$, $\R^d\ni x\mapsto0\in\R$, and
 $\hsparen{\boldsymbol\eta_{d,N,1},\boldsymbol\eta_{d,N,2},\ldots,\boldsymbol\eta_{d,N,\mathfrak r_{d,N}},
 \xi_{1,0}^{\hsparen{0}},\xi_{2,0}^{\hsparen{0}},\ldots}\colon\Omega\to\R^\N$ are measurable;
 the fact that for all $d,N,m\in\N$ it holds that
 $\hsset{\omega\in\Omega\colon\mathfrak r_{d,N}=0}=\varnothing$ and
 $\hsset{\omega\in\Omega\colon\mathfrak r_{d,N}=m}\in\hsset{\varnothing,\Omega}$;
}{\cref{prop:cost:clock-modules.measurable,prop:cost:clock-modules.finite-seed}\dott}
\startnewargseq
\argument{
 \lref{error-constant}; \lref{work-constants}; \lref{error-estimate}; \lref{uniform-work};
 the fact that for all $\varepsilon\in\hsopenclosed{0,1}$, $N\in\N$ with
 $N=\max\hsset{1,\hsceil{3\log_4\hsparen{\mathfrak c_1/\varepsilon}}}$ it holds that
 $\hsparen{\mathfrak c_1/\varepsilon}^3\le4^N\le4\max\hsset{1,\hsparen{\mathfrak c_1/\varepsilon}^3}$;
}{that for all $d,N\in\N$, $\varepsilon\in\hsopenclosed{0,1}$ with
$N=\max\hsset{1,\hsceil{3\log_4\hsparen{\mathfrak c_1/\varepsilon}}}$ it holds that
$\max_{i\in I}\sup_{x\in\R^d}\LpNorm{\mathbf v_{i,d,N}\hsparen{T,x}-u_{i,d}\hsparen{T,x}}_{L^2\hsparen{\Prob;\R}}\le \mathfrak c_1\,4^{-N/3}\le\varepsilon$ and
\begin{equation}\llabel{accuracy-work}
 \max_{i\in I}\sup_{x\in\R^d,\,\omega\in\Omega}\work\hsparen{\mathcal T_{i,d,N}\hsparen{x,\omega}}
 \le \mathfrak c_2\hsparen{d+1}^n2^{6N}
 \le \mathfrak c_3\hsparen{d+1}^n\varepsilon^{-9}\dott
\end{equation}}
\argument{
 \cref{set:cost:work.finite-execution}; \cref{set:cost:allocation.root-trace}; \cref{set:cost:allocation.program-work};
 \lref{program-output}; \lref{root-bound}; \lref{error-constant}; \lref{work-constants}; \lref{error-estimate}; \lref{uniform-work}; \lref{accuracy-work};
}{\cref{prop:cost:clock-modules.expected-root,prop:cost:clock-modules.finite-trace,prop:cost:clock-modules.evaluation,prop:cost:clock-modules.error-work,prop:cost:clock-modules.work,prop:cost:clock-modules.accuracy}\dott}
\end{aproof}

\subsection{Complexity bounds}\label{sec:complexity:bounds}

\begin{athm}{theorem}{thm:cost:budget}
Assume \cref{set:cost:family}, let $H_1,H_2\in\R$ satisfy
$H_1=\max\hsset[\big]{1,\hsbrackets{\hsparen{L_3+TL_0}^2+\hsparen{L_4+2L_0\hsparen{T/\pi}^{1/2}}^2}^{1/2}}$
and $H_2=\max\hsset{1,L_1\hsparen{\sqrt\pi T+\sqrt T}}$,
for every $\delta\in\hsopenclosed{0,1}$ let $\mathfrak n_\delta=2\min\hsset{j\in\N\colon H_1\hsparen{H_2}^{2j}\le\delta j!}$,
for every $d\in\N$, $\delta\in\hsopenclosed{0,1}$ let $\mathfrak K_{d,\delta}\in\hsclosedopen{0,\infty}$,
for every $a=\hsparen{d,\delta,n}\in\mathbb I$, $j\in\hsset{1,2,\ldots,n}$, $\vartheta\in\Theta$ let
$q_{a,j}^\vartheta\in\R$, $m_{a,j}^\vartheta\in\N$ satisfy
$\hsparen{16n}^{-1}\theta\le1-2q_{a,j}^\vartheta\le\hsparen{8n}^{-1}\theta$ and
\begin{equation}\llabel{replica-bound}
 \hsbrackets{\hsparen{m_{a,j}^\vartheta-1}\hsparen{1-q_{a,j}^\vartheta}}^{1-\theta j/n}
 \hsbrackets[\big]{1-2^{-\theta/\hsparen{2n-\theta\hsparen{j-1}}}\hsparen{2q_{a,j}^\vartheta}^{\theta j/n-1}}
 <\hsbrackets{12\hsparen{1+M\mathfrak K_{d,\delta}}}^{2-\theta j/n},
\end{equation}
for every $i\in\hsset{1,2,\ldots,m_{a,j}^\vartheta}$ let
$J_{a,j,i}^\vartheta\colon\Omega\to\N_0$ be a \RV\ with
$\forall\,\ell\in\N_0\colon\Prob\hsparen{J_{a,j,i}^\vartheta=\ell}
=\hsparen{1-q_{a,j}^\vartheta}\hsparen{q_{a,j}^\vartheta}^\ell$,
and let $\mathsf N_{a,j}^\vartheta\colon\Omega\to\N$ satisfy
\begin{equation}\llabel{state-count}
 \mathsf N_{a,j}^\vartheta=\textstyle\sum_{i=1}^{m_{a,j}^\vartheta}
 \hsparen[\big]{2^{J_{a,j,i}^\vartheta}+\mathbf1_{\N}\hsparen{J_{a,j,i}^\vartheta}2^{J_{a,j,i}^\vartheta-1}},
\end{equation}
assume for all $a=\hsparen{d,\delta,n}\in\mathbb I$ that
$\sigma\hsparen{J_{a,j,i}^\vartheta\colon j\in\hsset{1,2,\ldots,n},\,i\in\hsset{1,2,\ldots,m_{a,j}^\vartheta}}$,
$\vartheta\in\Theta$, are independent,
for every $a\in\mathbb I$, $j\in\N_0$, $\vartheta\in\Theta$ let
$W_{a,j}^\vartheta\colon\Omega\to\hsclosedopen{0,\infty}$ be a \RV,
assume for all $a=\hsparen{d,\delta,n}\in\mathbb I$, $j\in\hsset{1,2,\ldots,n}$, $\vartheta\in\Theta$ that
$W_{a,0}^\vartheta=32D_{d,\delta}$ and
\begin{equation}\llabel{block-recurrence}
 W_{a,j}^\vartheta
 =D_{d,\delta}\hsbrackets[\Big]{32+16\mathsf N_{a,j}^\vartheta
 +32\textstyle\sum_{i=1}^{m_{a,j}^\vartheta}\hsparen{J_{a,j,i}^\vartheta+1}}
 +W_{a,j-1}^{\vartheta\mathbin{\tupleconcat}\hsparen{2}}
 +\textstyle\sum_{k=1}^{\mathsf N_{a,j}^\vartheta}
 W_{a,j-1}^{\vartheta\mathbin{\tupleconcat}\hsparen{1,0,k}},
\end{equation}
assume for all $a=\hsparen{d,\delta,n}\in\mathbb I$ that
$\Prob\hsparen{K_a\le W_{a,n}^{\hsparen{0}}}=1$, and let $c\in\hsparen{0,\infty}$ satisfy
\begin{equation}\llabel{work-constant}
 c=\max\hsset[\Bigg]{
 1+16\hsbrackets[\bigg]{\frac{96\hsparen{1+M}}{\theta}}^{(2-\theta)/(1-\theta)},
 336\hsparen{10^{6(2-\theta)/(1-\theta)+24}}M^{(2-\theta)/(1-\theta)}\hsparen{1+\ln M}}\ifnocf.
\end{equation}
\cfload[.]
Then for all $a=\hsparen{d,\delta,n}\in\mathbb I$,
$\varepsilon\in\hsopenclosed{0,1}$ with $\delta=\varepsilon/8$ and $n=\mathfrak n_\delta$
there exist a measurable $U_{d,\varepsilon}\colon\R^d\times\Omega\to\R$ and
$\mathfrak A_{d,\varepsilon}\in\mathsf{Procedure}$ with
$\mathsf{Input}_{\mathfrak A_{d,\varepsilon}}=\R^d$, $\mathsf{Seed}_{\mathfrak A_{d,\varepsilon}}=\Omega$,
and $\mathsf{Data}_{\mathfrak A_{d,\varepsilon}}=\mathsf{Data}_{R_{a,1}}$ such that
\begin{enumerate}[label=(\roman*)]
\item\llabel{finite} it holds that $U_{d,\varepsilon}$ has a \finiteseed,
\item\llabel{error} it holds that
$\sup_{x\in\R^d}\LpNorm{U_{d,\varepsilon}\hsparen{x}-u_d\hsparen{T,x}}_{L^2\hsparen{\Prob;\R}}\le\varepsilon$,
\item\llabel{termination} it holds for all $x\in\R^d$ that
$\mathsf{length}_{\mathfrak A_{d,\varepsilon}}\hsparen{x}<\infty$,
\item\llabel{evaluation} it holds for all $x\in\R^d$ that
$\mathsf{Result}_{\mathfrak A_{d,\varepsilon}}\hsparen{x}=\hsparen{U_{d,\varepsilon}\hsparen{x}}$, and
\item\llabel{work} it holds that
\begin{equation}\llabel{work-bound}
 \sup_{x\in\R^d,\,\omega\in\Omega}\work\hsparen{\mathsf{record}_{\mathfrak A_{d,\varepsilon}}\hsparen{x,\omega}}
 \le c^{n+2}D_{d,\delta}\hsparen{1+\hsabs{\ln\delta}}
 \hsbrackets[\Bigg]{\frac{\hsparen{n\hsparen{1+\mathfrak K_{d,\delta}}}^{n+1}}{\delta}}^{\hsparen{2-\theta}/\hsparen{1-\theta}}.
\end{equation}
\end{enumerate}
\cfout
\end{athm}
\begin{aproof}
\csname @cref@compressfalse\endcsname
Throughout this proof let $\lambda,\mathbf c\in\R$ satisfy
$\lambda=1+16\hsbrackets{96\hsparen{1+M}/\theta}^{\hsparen{2-\theta}/\hsparen{1-\theta}}$ and
$\mathbf c=3\hsparen{10^{6(2-\theta)/(1-\theta)+24}}M^{(2-\theta)/(1-\theta)}\hsparen{1+\ln M}$
and for every $a=\hsparen{d,\delta,n}\in\mathbb I$ let $\beta_a\in\R$ satisfy
$\beta_a=\lambda\hsbrackets{n\hsparen{1+\mathfrak K_{d,\delta}}}^{\hsparen{2-\theta}/\hsparen{1-\theta}}$ \cfload.
\startnewargseq
\argument{
 \lref{replica-bound};
 the assumption that $\theta\in\hsparen{0,1}$;
 the fact that for all $s\in\hsbrackets{0,1/2}$ it holds that
 $\log_2\hsparen{1-s}\ge-2s$;
}{that for all $a=\hsparen{d,\delta,n}\in\mathbb I$, $j\in\hsset{1,2,\ldots,n}$, $\vartheta\in\Theta$ it holds that
$0<1-\theta\le1-\theta j/n<1$, $0<q_{a,j}^\vartheta<1/2$, and
\begin{equation}\llabel{geometric-gap}
 -\log_2\hsparen[\big]{2^{-\theta/\hsparen{2n-\theta\hsparen{j-1}}}\hsparen{2q_{a,j}^\vartheta}^{\theta j/n-1}}
 =\frac{\theta}{2n-\theta\hsparen{j-1}}+\hsparen[\Big]{1-\frac{\theta j}{n}}\log_2\hsparen{2q_{a,j}^\vartheta}
 \ge\frac{\theta}{2n}-\frac{\theta}{4n}=\frac{\theta}{4n}\dott
\end{equation}}
\argument{
 \lref{replica-bound}; \lref{geometric-gap};
 the assumption that $M\ge1$;
 the fact that for all $s\in\hsbrackets{0,1/2}$ it holds that $1-2^{-s}\ge s/2$;
 the fact that for all $n\in\N$, $j\in\hsset{1,2,\ldots,n}$ it holds that
 $\hsparen{1-\theta j/n}^{-1}\le\hsparen{1-\theta}^{-1}$;
}{that for all $a=\hsparen{d,\delta,n}\in\mathbb I$, $j\in\hsset{1,2,\ldots,n}$, $\vartheta\in\Theta$ it holds that
$1-2^{-\theta/\hsparen{2n-\theta\hsparen{j-1}}}\hsparen{2q_{a,j}^\vartheta}^{\theta j/n-1}
\ge1-2^{-\theta/\hsparen{4n}}\ge\hsparen{8n}^{-1}\theta$ and
\begin{equation}\llabel{replica-count}
 \frac{8nm_{a,j}^\vartheta}{\theta}\le\frac{8n}{\theta}
 +2\hsbrackets[\Big]{\frac{96n\hsparen{1+M\mathfrak K_{d,\delta}}}{\theta}}^{\hsparen{2-\theta}/\hsparen{1-\theta}}
 \le4\hsbrackets[\Big]{\frac{96n\hsparen{1+M\mathfrak K_{d,\delta}}}{\theta}}^{\hsparen{2-\theta}/\hsparen{1-\theta}}\dott
\end{equation}}
\argument{
 \lref{replica-bound}; \lref{state-count}; \lref{geometric-gap}; \lref{replica-count};
 the assumption that for all $a=\hsparen{d,\delta,n}\in\mathbb I$, $j\in\hsset{1,2,\ldots,n}$, $\vartheta\in\Theta$,
 $i\in\hsset{1,2,\ldots,m_{a,j}^\vartheta}$, $\ell\in\N_0$ it holds that
 $\Prob\hsparen{J_{a,j,i}^\vartheta=\ell}=\hsparen{1-q_{a,j}^\vartheta}\hsparen{q_{a,j}^\vartheta}^\ell$;
 the fact that for all $d\in\N$, $\delta\in\hsopenclosed{0,1}$ it holds that
 $1+M\mathfrak K_{d,\delta}\le\hsparen{1+M}\hsparen{1+\mathfrak K_{d,\delta}}$;
}{that for all $a=\hsparen{d,\delta,n}\in\mathbb I$, $j\in\hsset{1,2,\ldots,n}$, $\vartheta\in\Theta$ it holds that
\begin{equation}\llabel{direct-calls}
 \begin{split}
 1+\E\hsbrackets{\mathsf N_{a,j}^\vartheta}
 &\le1+2m_{a,j}^\vartheta\textstyle\sum_{\ell=0}^\infty\hsparen{1-q_{a,j}^\vartheta}\hsparen{2q_{a,j}^\vartheta}^\ell
 =1+\frac{2m_{a,j}^\vartheta\hsparen{1-q_{a,j}^\vartheta}}{1-2q_{a,j}^\vartheta}\\
 &\le1+\frac{32nm_{a,j}^\vartheta}{\theta}
 \le1+16\hsbrackets[\Big]{\frac{96n\hsparen{1+M\mathfrak K_{d,\delta}}}{\theta}}^{\hsparen{2-\theta}/\hsparen{1-\theta}}\le\beta_a\dott
 \end{split}
\end{equation}}
\argument{
 \lref{state-count};
 the fact that for all $\ell\in\N_0$ it holds that $\ell+1\le2^\ell$;
}{that for all $a=\hsparen{d,\delta,n}\in\mathbb I$, $j\in\hsset{1,2,\ldots,n}$, $\vartheta\in\Theta$ it holds that
\begin{equation}\llabel{local-charge}
 32+16\mathsf N_{a,j}^\vartheta+32\textstyle\sum_{i=1}^{m_{a,j}^\vartheta}\hsparen{J_{a,j,i}^\vartheta+1}
 \le32+48\mathsf N_{a,j}^\vartheta\le80\mathsf N_{a,j}^\vartheta\dott
\end{equation}}
\argument{
 \lref{state-count}; \lref{block-recurrence};
 the fact that for all $\ell\in\N$, $v=\hsparen{v_1,v_2,\ldots}\in\hsclosedopen{0,\infty}^\N$ it holds that
 $\sum_{k=1}^\ell v_k=\sum_{k=1}^\infty\mathbf1_{\hsclosedopen{k,\infty}}\hsparen{\ell}v_k$;
}{that for all $a=\hsparen{d,\delta,n}\in\mathbb I$, $j\in\hsset{0,1,\ldots,n}$, $\vartheta\in\Theta$,
$B\in\mathcal B\hsparen{\hsclosedopen{0,\infty}}$ it holds that
\begin{equation}\llabel{subtree}
 \hsparen{W_{a,j}^\vartheta}^{-1}\hsparen{B}\in
 \sigma\hsparen[\big]{J_{a,h,i}^{\vartheta\mathbin{\tupleconcat}\eta}
 \colon\eta\in\hsset{\varnothing}\cup\Theta,\ h\in\hsset{1,2,\ldots,n},\
 i\in\hsset{1,2,\ldots,m_{a,h}^{\vartheta\mathbin{\tupleconcat}\eta}}}\dott
\end{equation}}
\argument{
 \lref{state-count}; \lref{subtree};
 the assumption that for all $a=\hsparen{d,\delta,n}\in\mathbb I$ it holds that
 $\sigma\hsparen{J_{a,j,i}^\vartheta\colon j\in\hsset{1,2,\ldots,n},\,i\in\hsset{1,2,\ldots,m_{a,j}^\vartheta}}$,
 $\vartheta\in\Theta$, are independent;
 the fact that for all $\vartheta,\eta\in\Theta$ it holds that $\vartheta\mathbin{\tupleconcat}\eta\ne\vartheta$;
 Tonelli's theorem;
}{that for all $a=\hsparen{d,\delta,n}\in\mathbb I$, $j\in\hsset{1,2,\ldots,n}$, $\vartheta\in\Theta$ it holds that
\begin{equation}\llabel{requested-calls}
 \E\hsbrackets[\Big]{\textstyle\sum_{k=1}^{\mathsf N_{a,j}^\vartheta}
 W_{a,j-1}^{\vartheta\mathbin{\tupleconcat}\hsparen{1,0,k}}}
 ={\textstyle\sum_{k=1}^\infty}\Prob\hsparen{\mathsf N_{a,j}^\vartheta\ge k}
 \E\hsbrackets{W_{a,j-1}^{\vartheta\mathbin{\tupleconcat}\hsparen{1,0,k}}}
 \le\E\hsbrackets{\mathsf N_{a,j}^\vartheta}
 \hsparen[\Big]{\sup_{\eta\in\Theta}\E\hsbrackets{W_{a,j-1}^\eta}}\dott
\end{equation}}
\argument{
 \lref{block-recurrence}; \lref{direct-calls}; \lref{local-charge}; \lref{requested-calls};
}{that for all $a=\hsparen{d,\delta,n}\in\mathbb I$, $j\in\hsset{1,2,\ldots,n}$, $\vartheta\in\Theta$ it holds that
\begin{equation}\llabel{single-term-recursion}
 80D_{d,\delta}+\E\hsbrackets{W_{a,j}^\vartheta}
 \le\hsparen{1+\E\hsbrackets{\mathsf N_{a,j}^\vartheta}}
 \hsbrackets[\bigg]{80D_{d,\delta}+\sup_{\eta\in\Theta}\E\hsbrackets{W_{a,j-1}^\eta}}
 \le\beta_a\hsbrackets[\bigg]{80D_{d,\delta}+\sup_{\eta\in\Theta}\E\hsbrackets{W_{a,j-1}^\eta}}\dott
\end{equation}}
\argument{
 \lref{block-recurrence}; \lref{single-term-recursion};
 the assumption that for all $a=\hsparen{d,\delta,n}\in\mathbb I$ it holds that $\Prob\hsparen{K_a\le W_{a,n}^{\hsparen{0}}}=1$;
 the assumption that for all $d\in\N$, $\delta\in\hsopenclosed{0,1}$ it holds that $D_{d,\delta}\ge1$;
}{that for all $a=\hsparen{d,\delta,n}\in\mathbb I$ it holds that
\begin{equation}\llabel{single-term-charge}
 \max\hsset{1,\E\hsbrackets{K_a}}
 \le80D_{d,\delta}+\sup_{\vartheta\in\Theta}\E\hsbrackets{W_{a,n}^\vartheta}
 \le\hsparen{\beta_a}^n\hsbrackets[\bigg]{80D_{d,\delta}+\sup_{\vartheta\in\Theta}\E\hsbrackets{W_{a,0}^\vartheta}}
 =112D_{d,\delta}\hsparen{\beta_a}^n\dott
\end{equation}}
\argument{
 \cref{set:cost:family.family-data}; \cref{set:cost:family.terminal-picard-bound};
 the assumption that $T>0$;
 the fact that for all $j\in\N$, $k\in\hsset{0,1,\ldots,2j-1}$ it holds that
 $\Gamma\hsparen{1+2j-k/2}\ge\Gamma\hsparen{1+j}=j!$;
 the binomial theorem;
}{that for all $j\in\N$ it holds that
\begin{equation}\llabel{even-depth-bound}
 \mathfrak e_{2j}
 \le\frac{H_1\hsparen{L_1}^{2j}}{j!}{\textstyle\sum_{k=0}^{2j-1}\binom{2j-1}{k}T^{2j-k/2}}
 =\frac{H_1\hsparen{L_1}^{2j}T\hsparen{T+\sqrt T}^{2j-1}}{j!}
 \le\frac{H_1\hsparen{H_2}^{2j}}{j!}\dott
\end{equation}}
\argument{
 \lref{even-depth-bound};
 the assumption that for all $\delta\in\hsopenclosed{0,1}$ it holds that
 $\mathfrak n_\delta=2\min\hsset{j\in\N\colon H_1\hsparen{H_2}^{2j}\le\delta j!}$;
 \cref{lem:cost:depth.existence} in \cref{lem:cost:depth}
 (applied with $c\curvearrowleft H_1$, $a\curvearrowleft H_2$ in the notation of \cref{lem:cost:depth});
}{that for all $\delta\in\hsopenclosed{0,1}$ it holds that
\begin{equation}\llabel{admissible-depth}
 \mathfrak e_{\mathfrak n_\delta}\le\delta
 \qquad\text{and}\qquad
 \hsset{j\in\N\colon\mathfrak e_{2j}\le\delta}\ne\varnothing\dott
\end{equation}}
\argument{
 \lref{admissible-depth};
 the fact that $\mathbf c\in\hsclosedopen{1,\infty}$ and
 $\mathbf c=3\hsparen{10^{6(2-\theta)/(1-\theta)+24}}M^{(2-\theta)/(1-\theta)}\hsparen{1+\ln M}$;
 \cref{thm:cost:modular.finite,thm:cost:modular.evaluation,thm:cost:modular.error} in \cref{thm:cost:modular}
 (applied for every $d\in\N$, $\delta\in\hsopenclosed{0,1}$ with
 $d\curvearrowleft d$, $\delta\curvearrowleft\delta$,
 $\xi\curvearrowleft\hsparen{\hsopenclosed{0,1}\ni s\mapsto2\min\hsset{j\in\N\colon\mathfrak e_{2j}\le s}\in\N}$,
 $b_0\curvearrowleft\mathbf c$, $\rho\curvearrowleft\delta$, $n\curvearrowleft\mathfrak n_\delta$ in the notation of \cref{thm:cost:modular});
}{that for all $a=\hsparen{d,\delta,n}\in\mathbb I$,
$\varepsilon\in\hsopenclosed{0,1}$ with $\delta=\varepsilon/8$
and $n=\mathfrak n_\delta$ there exist a measurable $U_{d,\varepsilon}\colon\R^d\times\Omega\to\R$ and
$\mathfrak A_{d,\varepsilon}\in\mathsf{Procedure}$ with
$\mathsf{Input}_{\mathfrak A_{d,\varepsilon}}=\R^d$, $\mathsf{Seed}_{\mathfrak A_{d,\varepsilon}}=\Omega$,
and $\mathsf{Data}_{\mathfrak A_{d,\varepsilon}}=\mathsf{Data}_{R_{a,1}}$ which satisfy that
\begin{enumerate}[label=\Roman*)]
\item\llabel{selected-finite} it holds that $U_{d,\varepsilon}$ has a \finiteseed,
\item\llabel{selected-evaluation} it holds for all $x\in\R^d$ that
$\mathsf{Result}_{\mathfrak A_{d,\varepsilon}}\hsparen{x}=\hsparen{U_{d,\varepsilon}\hsparen{x}}$,
\item\llabel{selected-error} it holds that
$\sup_{x\in\R^d}\LpNorm{U_{d,\varepsilon}\hsparen{x}-u_d\hsparen{T,x}}_{L^2\hsparen{\Prob;\R}}
\le\delta+\mathfrak e_n+\sqrt2\delta\le\hsparen{2+\sqrt2}\delta\le\varepsilon$, and
\item\llabel{selected-charge} it holds that
\begin{equation}\llabel{selected-work}
 \sup_{x\in\R^d,\,\omega\in\Omega}\work\hsparen{\mathsf{record}_{\mathfrak A_{d,\varepsilon}}\hsparen{x,\omega}}
 \le \mathbf{c}\max\hsset{1,\E\hsbrackets{K_a}}\delta^{-\hsparen{2-\theta}/\hsparen{1-\theta}}\hsparen{1+\hsabs{\ln\delta}}\dott
\end{equation}
\end{enumerate}}
\startnewargseq
\argument{
 \lref{work-constant}; \lref{single-term-charge};
}{that for all $a=\hsparen{d,\delta,n}\in\mathbb I$ it holds that
\begin{equation}\llabel{budget-comparison}
 \mathbf{c}\max\hsset{1,\E\hsbrackets{K_a}}\le112\mathbf{c}D_{d,\delta}\hsparen{\beta_a}^n
 \le c^{n+2}D_{d,\delta}\hsparen{n\hsparen{1+\mathfrak K_{d,\delta}}}^{\hsparen{n+1}\hsparen{2-\theta}/\hsparen{1-\theta}}\dott
\end{equation}}
\argument{
 \cref{set:cost:work.infinite-execution};
 \cref{thm:cost:budget.selected-finite,thm:cost:budget.selected-evaluation,thm:cost:budget.selected-error,thm:cost:budget.selected-charge};
 \lref{budget-comparison};
}{\cref{thm:cost:budget.finite,thm:cost:budget.error,thm:cost:budget.termination,thm:cost:budget.evaluation,thm:cost:budget.work}\dott}
\end{aproof}

\subsection{Uniform complexity with time and spatial dependence}\label{sec:spacetime}
\begin{athm}{theorem}{thm:spacetime}
Assume \cref{set:oracle:spacetime}, let $\theta\in\hsclosedopen{0,1}$, $\eta\in\hsparen{0,\infty}$,
$\Omega=\hsparen{\R\times\hsbrackets{0,1}}^\N$, $\mathcal S=\mathcal B\hsparen{\Omega}$,
$\Prob=\hsparen{\mathcal N\hsparen{0,1}\otimes\operatorname{Unif}\hsparen{\hsbrackets{0,1}}}^{\otimes\N}$,
for every $d\in\N$ let $D_{\hsparen{d,1}}=D_{\hsparen{d,2}}=\N$, $D_{\hsparen{d,3}}=\R^d$,
$D_{\hsparen{d,4}}=\hsbrackets{0,T}\times\R^{2d+1}$,
for every $d\in\N$, $i\in\hsset{1,2,3,4}$ let
$\phi_{\hsparen{d,i}}\colon\Omega\times D_{\hsparen{d,i}}\to\R$ and
$\varphi_{\hsparen{d,i}}\colon\Omega\times D_{\hsparen{d,i}}\to\hsset{1}$ be functions,
assume for all $d,m\in\N$, $\omega=\hsparen{\omega_1,\omega_2,\ldots}\in\Omega$,
$t\in\hsbrackets{0,T}$, $x\in\R^d$, $z\in\R^{d+1}$ that
\begin{equation}\llabel{oracles}
 \hsparen{\phi_{\hsparen{d,1}}\hsparen{\omega,m},\phi_{\hsparen{d,2}}\hsparen{\omega,m},
 \phi_{\hsparen{d,3}}\hsparen{\omega,x},\phi_{\hsparen{d,4}}\hsparen{\omega,\hsparen{t}\mathbin{\tupleconcat}x\mathbin{\tupleconcat}z}}
 =\omega_m\mathbin{\tupleconcat}\hsparen{g_d\hsparen{x},F_d\hsparen{t,x,z}},
\end{equation}
and for every $d\in\N$ let $\mathcal D_d=\hsparen[\big]{\coord{\hsparen{1,1,d,2d+2}}{i},1,D_{\hsparen{d,i}},\phi_{\hsparen{d,i}},\varphi_{\hsparen{d,i}}}_{i\in\hsset{1,2,3,4}}$ \cfload.
Then there exist $c\in\hsparen{0,\infty}$ and
$u_d=\hsparen{u_d\hsparen{t,x}}_{\hsparen{t,x}\in\hsbrackets{0,T}\times\R^d}
\in C\hsparen{\hsbrackets{0,T}\times\R^d,\R}$, $d\in\N$, such that
\begin{enumerate}[label=(\roman*),noitemsep]
\item\llabel{solution} it holds for all $d\in\N$ that $u_d$ is a \mildsolution\ solution of $\hsparen{F_d,g_d}$,
\item\llabel{identity} it holds for all $d\in\N$, $t\in\hsbrackets{0,T}$, $x\in\R^d$ that
\begin{equation}\llabel{eq:spacetime:pde}
 u_d\hsparen{t,x}=\hsparen{\heatP_tg_d}\hsparen{x}
 +{\textstyle\int_0^t\hsparen[\big]{\heatP_{t-s}F_d\hsparen{s,\cdot,\hsparen{u_d\hsparen{s,\cdot},\hsparen{\grad[x]{u_d}}\hsparen{s,\cdot}}}}\hsparen{x}\dd s},
\end{equation}
\item\llabel{uniqueness} for all $d\in\N$, $v\in C\hsparen{\hsbrackets{0,T}\times\R^d,\R}$
with the property that $v$ is a \mildsolution\ solution of $\hsparen{F_d,g_d}$ we have that $v=u_d$, and
\item\llabel{approximation} for all $d\in\N$, $\varepsilon\in\hsopenclosed{0,1}$ there exist a measurable
$U\colon\R^d\times\Omega\to\R$ and $\mathcal T\in\programspace\hsparen{\Omega,\mathcal D_d,1}$
with $\coord{\mathcal T}{3}\ge d$ such that
\begin{enumerate}[label=(\alph*),noitemsep]
\item\llabel{finite} it holds that $U$ has a \finiteseed,
\item\llabel{error} it holds that
$\sup_{x\in\R^d}\LpNorm{U\hsparen{x}-u_d\hsparen{T,x}}_{L^2\hsparen{\Prob;\R}}\le\varepsilon$, and
\item\llabel{work} for all $x\in\R^d$, $\omega\in\Omega$ there exists
$\hsparen{\ell,\mathsf p,V,\mu,\mathsf t}\in\registerrun\hsparen{\mathcal T,
 x\mathbin{\tupleconcat}\mathop{\tupleconcat}\nolimits_{j=1}^{\coord{\mathcal T}{3}-d}\hsparen{0},\omega}$
such that
$\operatorname{sel}_{\coord{\mathcal T}{3},1}\hsparen{V\hsparen{\ell},\coord{\mathcal T}{6}}
=\hsparen{U\hsparen{x,\omega}}$ and
\begin{equation}\llabel{work-bound}
 \work\hsparen{\mathop{\tupleconcat}\nolimits_{j=1}^{\ell}\hsparen{\mu\hsparen{j-1}}}
 +d{\textstyle\sum_{j=0}^{\ell-1}\mathbf1_{\hsset{\hsparen{1,4}}}\hsparen{\mathsf t\hsparen{j}}}
 \le c\hsparen{d+1}^2\varepsilon^{-\hsparen{3\hsparen{2-\theta}/\hsparen{1-\theta}+\eta}}.
\end{equation}
\end{enumerate}
\end{enumerate}
\cfout
\end{athm}
\begin{aproof}
\csname @cref@compressfalse\endcsname
\startnewargseq
\argument{
 \cref{set:oracle:spacetime.eq:spacetime:bounds}; \cref{set:oracle:spacetime.state-modulus};
 the countable product measure theorem; the mean value theorem;
}{that $\hsparen{\Omega,\mathcal S,\Prob}$ is a probability space and that for all $d\in\N$,
$t\in\hsbrackets{0,T}$, $z\in\R^{d+1}$, $R\in\hsclosedopen{1,\infty}$ it holds that
\begin{equation}\llabel{analytic-data}
 \min\hsset{L_0,L_1,L_2,G_0,G_1,K_R}\ge0
 \qquad\text{and}\qquad
 \lipconstant\hsparen{F_d\hsparen{t,\cdot,z}}\le L_2\dott
\end{equation}}
\argument{
 \cref{set:oracle:spacetime.eq:spacetime:bounds}; \lref{analytic-data};
 the assumption that $T>0$;
 the assumption that for all $d\in\N$ it holds that $g_d\in C\hsparen{\R^d,\R}$ and
 $F_d\in C\hsparen{\hsbrackets{0,T}\times\R^d\times\R^{d+1},\R}$;
 \cref{prop:analytic:solution-h.solution,prop:analytic:solution-h.uniqueness} in \cref{prop:analytic:solution-h}
 (applied for every $d\in\N$ with $d\curvearrowleft d$, $T\curvearrowleft T$, $L_1\curvearrowleft L_0$,
 $L_2\curvearrowleft L_1$, $L_3\curvearrowleft L_2$, $L_4\curvearrowleft G_0$, $L_5\curvearrowleft G_1$,
 $F\curvearrowleft F_d$, $g\curvearrowleft g_d$ in the notation of \cref{prop:analytic:solution-h});
}{that there exist $u_d=\hsparen{u_d\hsparen{t,x}}_{\hsparen{t,x}\in\hsbrackets{0,T}\times\R^d}
\in C\hsparen{\hsbrackets{0,T}\times\R^d,\R}$, $d\in\N$, which satisfy that
for all $d\in\N$ it holds that
\begin{equation}\llabel{solutions}
 \hsset[\big]{v\in C\hsparen{\hsbrackets{0,T}\times\R^d,\R}\colon
 v\text{ is a \mildsolution\ solution of }\hsparen{F_d,g_d}}=\hsset{u_d}\dott
\end{equation}}
\startnewargseq
\argument{
 \cref{def:analytic:mild-h.identity}; \lref{solutions};
}{\cref{thm:spacetime.solution,thm:spacetime.identity,thm:spacetime.uniqueness}\dott}
In the following let $\lambda_1,\lambda_2,\lambda_3,\rho\in\R$ satisfy
$\lambda_1=1+\mathrm e^{L_1T}\hsparen{G_0+TL_0+G_1+TL_2}$,
$\lambda_2=L_0+2\lambda_1 L_1$, $\lambda_3=L_1+\hsparen{2\lambda_1}^{-1}5\lambda_2$,
and $\rho=1+G_0+T\lambda_2+G_1+2\lambda_2\hsparen{T/\pi}^{1/2}$,
let $\kappa,B\in\R$ satisfy
\begin{equation}\llabel{regularization-constants}
 \kappa=100\hsparen{1+\lambda_1}^2\hsparen{1+\lambda_2+L_1+L_2+K_{2\lambda_1+1}}
 \quad\text{and}\quad
 B=10^6\hsparen{1+T+\lambda_1+\lambda_2+L_1+L_2+G_0+G_1}^4,
\end{equation}
and let $\alpha_1,\alpha_2,\ldots,\alpha_7\in\R$ satisfy
$\alpha_1=\theta+\mathbf1_{\hsset{0}}\hsparen{\theta}\eta\hsparen{6+\eta}^{-1}$,
$\alpha_2=1+\hsparen{1-\alpha_1}^{-1}$, $\alpha_3=\max\hsset{1,\lambda_3\hsparen{\sqrt\pi T+\sqrt T}}$,
$\alpha_4=1+\hsparen{4\sqrt3\pi B}^4T$, $\alpha_5=2\hsparen{1+G_0+2G_1+2\pi BT}$,
$\alpha_6=\alpha_5 \mathrm e^{\alpha_4 T}$, and
\begin{equation}\llabel{moment-constants}
 \alpha_7=\hsparen[\Big]{\frac{10^6}{\alpha_1}}^{4/\hsparen{1-\alpha_1}}\hsbrackets{1+\hsparen{1+\kappa}\alpha_6}^{\alpha_2}\ifnocf.
\end{equation}
\cfload[.]
\startnewargseq
\argument{
 \lref{moment-constants};
 the assumption that $\theta\in\hsclosedopen{0,1}$;
 the assumption that $\eta>0$;
}{that
\begin{equation}\llabel{accuracy-exponent}
 0<\alpha_1<1\qquad\text{and}\qquad
 3\alpha_2+\frac{\eta}{2}\le\frac{3\hsparen{2-\theta}}{1-\theta}+\eta\dott
\end{equation}}
\argument{
 \lref{analytic-data}; \lref{regularization-constants}; \lref{moment-constants};
 \cref{lem:cost:depth.existence} in \cref{lem:cost:depth}
 (applied with $c\curvearrowleft8\rho$, $a\curvearrowleft \alpha_3$ in the notation of \cref{lem:cost:depth});
}{that there exists $\nu\colon\hsopenclosed{0,1}\to\N$ which satisfies that for all
$\varepsilon\in\hsopenclosed{0,1}$ it holds that
\begin{equation}\llabel{depth}
 \nu\hsparen{\varepsilon}=2\min\hsset{j\in\N\colon8\rho\hsparen{\alpha_3}^{2j}\le\varepsilon j!}
 \qquad\text{and}\qquad
 8\rho\hsparen{\alpha_3}^{\nu\hsparen{\varepsilon}}\le\varepsilon\,\Gamma\hsparen[\Big]{1+\frac{\nu\hsparen{\varepsilon}}2}\dott
\end{equation}}
In the following for every $\varepsilon\in\hsopenclosed{0,1}$ let $N_\varepsilon,h_\varepsilon,Q_\varepsilon\in\N$ satisfy
$N_\varepsilon=\hsceil{\hsparen{512\alpha_6/\varepsilon}^{\alpha_2}}$, $h_\varepsilon=\min\hsset{j\in\hsset{3,5,7,\ldots}\colon 2^j\varepsilon^2\ge64\hsparen{\alpha_6}^2}$, and
\begin{equation}\llabel{budgets}
 Q_\varepsilon=\hsceil[\big]{32N_\varepsilon\hsbrackets{\hsparen{3+\alpha_7}\hsparen{\nu\hsparen{\varepsilon}}^{\alpha_2}}^{\nu\hsparen{\varepsilon}}}\ifnocf.
\end{equation}
\cfload[.]
\startnewargseq
\argument{
 \lref{moment-constants}; \lref{accuracy-exponent}; \lref{depth}; \lref{budgets};
 the assumption that $\eta>0$;
 \cref{lem:cost:absorption} (applied with $x\curvearrowleft8\rho$, $y\curvearrowleft \alpha_3$, $z\curvearrowleft \alpha_2$,
 $t\curvearrowleft\eta/4$, $A\curvearrowleft3+\alpha_7$, $n\curvearrowleft\nu$, $K\curvearrowleft0$
 in the notation of \cref{lem:cost:absorption});
}{that
\begin{equation}\llabel{budget-estimates}
 \sup_{\varepsilon\in\hsopenclosed{0,1}}\frac{h_\varepsilon}{1+\hsabs{\ln\varepsilon}}<\infty
 \qquad\text{and}\qquad
 \sup_{\varepsilon\in\hsopenclosed{0,1}}\varepsilon^{3\alpha_2+\eta/4}Q_\varepsilon<\infty\dott
\end{equation}}
\startnewargseq
\argument{
 \lref{accuracy-exponent}; \lref{budget-estimates};
 the fact that $\sup_{s\in\hsopenclosed{0,1}}s^{\eta/4}\hsparen{1+\hsabs{\ln s}}^2<\infty$;
}{that there exists $c\in\hsparen{0,\infty}$ which satisfies that for all
$\varepsilon\in\hsopenclosed{0,1}$ it holds that
\begin{equation}\llabel{scalar-budget}
 10^5 h_\varepsilon\hsparen{Q_\varepsilon+h_\varepsilon}
 \le c\varepsilon^{-\hsparen{3\hsparen{2-\theta}/\hsparen{1-\theta}+\eta}}\dott
\end{equation}}
We claim that for all $d\in\N$, $\varepsilon\in\hsopenclosed{0,1}$ it holds that
\begin{enumerate}[label=\Roman*),noitemsep]
\item\llabel{claim-approximation} there exist a measurable $U\colon\R^d\times\Omega\to\R$ and
$\mathcal T\in\programspace\hsparen{\Omega,\mathcal D_d,1}$ with $\coord{\mathcal T}{3}\ge d$ such that
\begin{enumerate}[label=\Alph*),noitemsep]
\item\llabel{claim-finite} it holds that $U$ has a \finiteseed,
\item\llabel{claim-error} it holds for all $x\in\R^d$ that
$\LpNorm{U\hsparen{x}-u_d\hsparen{T,x}}_{L^2\hsparen{\Prob;\R}}\le\varepsilon$, and
\item\llabel{claim-work} for all $x\in\R^d$, $\omega\in\Omega$ there exists
$\hsparen{\ell,\mathsf p,V,\mu,\mathsf t}\in\registerrun\hsparen{\mathcal T,
 x\mathbin{\tupleconcat}\mathop{\tupleconcat}\nolimits_{j=1}^{\coord{\mathcal T}{3}-d}\hsparen{0},\omega}$
such that
$\operatorname{sel}_{\coord{\mathcal T}{3},1}\hsparen{V\hsparen{\ell},\coord{\mathcal T}{6}}
=\hsparen{U\hsparen{x,\omega}}$ and
\begin{equation}\llabel{approximation-claim}
 \begin{split}
 &\work\hsparen{\mathop{\tupleconcat}\nolimits_{j=1}^{\ell}\hsparen{\mu\hsparen{j-1}}}
 +d{\textstyle\sum_{j=0}^{\ell-1}\mathbf1_{\hsset{\hsparen{1,4}}}\hsparen{\mathsf t\hsparen{j}}}\\
 &\quad\le\hsparen{10^4+8}\hsparen{d+1}^2h_\varepsilon Q_\varepsilon+\frac{h_\varepsilon\hsparen{h_\varepsilon-1}}2+2
 \end{split}
\end{equation}
\end{enumerate}
and
\item\llabel{claim-budget} it holds that
\begin{equation}\llabel{program-budget}
 \hsparen{10^4+8}\hsparen{d+1}^2h_\varepsilon Q_\varepsilon+\frac{h_\varepsilon\hsparen{h_\varepsilon-1}}2+2
 \le c\hsparen{d+1}^2\varepsilon^{-\hsparen{3\hsparen{2-\theta}/\hsparen{1-\theta}+\eta}}\ifnocf.
\end{equation}
\end{enumerate}
\cfload[.]
In the following let $d\in\N$, $\varepsilon\in\hsopenclosed{0,1}$, $n=\nu\hsparen{\varepsilon}$,
$\tau=\varepsilon\hsbrackets{1+\mathrm e^{\lambda_3 T}\hsparen{G_1+T\hsparen{\lambda_3+L_2}}}^{-1}\hsparen{16d+8}^{-1}$,
$\Theta=\bigcup_{k=1}^\infty\hsparen{\N_0}^k$,
let $\gamma\colon\Theta\times\N\to\N$ be bijective,
for every $\vartheta\in\Theta$, $m\in\N$ let
$\xi_m^\vartheta=\hsparen{\xi_{m,1}^\vartheta,\ldots,\xi_{m,m}^\vartheta}\colon\Omega\to\R^m$
satisfy for all $k\in\hsset{1,2,\ldots,m}$ that
$\xi_{m,k}^\vartheta=\phi_{\hsparen{d,1}}\hsparen{\cdot,\gamma\hsparen{\vartheta,k}}$,
for every $\vartheta\in\Theta$ let $\zeta^\vartheta\colon\Omega\to\hsbrackets{0,1}$ satisfy
$\zeta^\vartheta=\phi_{\hsparen{d,2}}\hsparen{\cdot,\gamma\hsparen{\vartheta,1}}$,
let $a\colon\R\to\R$ and $\chi\colon\R\to\R$ satisfy for all $s\in\R$ that
$a\hsparen{s}=\clip_{0,1}\hsparen{\hsparen{s-\hsparen{\lambda_1}^2}\hsbrackets{3\hsparen{\lambda_1}^2}^{-1}}$
and $\chi\hsparen{s}=1-10\hsparen{a\hsparen{s}}^3+15\hsparen{a\hsparen{s}}^4-6\hsparen{a\hsparen{s}}^5$,
let $f\colon\hsbrackets{0,T}\times\R^d\times\R^{d+1}\to\R$ satisfy for all
$t\in\hsbrackets{0,T}$, $x\in\R^d$, $z\in\R^{d+1}$ that
$f\hsparen{t,x,z}=\chi\hsparen{\hsabs{z}^2}F_d\hsparen{t,x,z}$,
let $\Phi=\hsparen{\Phi\hsparen{t,x,w}}_{t\in\hsbrackets{0,T},\,x\in\R^d,\,w=\hsparen{w_1,w_2}\in\R\times\R^d}
\colon\hsbrackets{0,T}\times\R^d\times\R^{d+1}\to\R$ and
$\Psi\colon\R^d\to\R$ satisfy for all $t\in\hsbrackets{0,T}$, $x\in\R^d$, $z\in\R^{d+1}$ that
\begin{equation}\llabel{regularization}
 \Phi\hsparen{t,x,z}=\E\hsbrackets{f\hsparen{t,x+\tau\xi_d^{\hsparen{1}},z+\tau\xi_{d+1}^{\hsparen{2}}}}
 \qquad\text{and}\qquad
 \Psi\hsparen{x}=\E\hsbrackets{g_d\hsparen{x+\tau\xi_d^{\hsparen{3}}}},
\end{equation}
let $\mathfrak C\colon\R^{d+1}\to\R^{d+1}$ satisfy for all $z\in\R^{d+1}$ that
$\mathfrak C\hsparen{z}=z\min\hsset{1,2\rho^2\hsparen{\rho^2+\hsabs{z}^2}^{-1}}$,
let
\begin{equation}\llabel{gaussian-oracle}
 \mathbf D=\hsparen[\big]{1,2d+1,\N,
 \hsparen{\Omega\times\N\ni\hsparen{\omega,j}\mapsto\xi_{2d+1}^{\hsparen{4,j}}\hsparen{\omega}\in\R^{2d+1}},
 \hsparen{\Omega\times\N\ni b\mapsto2d+1\in\hsclosedopen{0,\infty}}},
\end{equation}
and for every $i\in\R$ let $H_i\colon\hsbrackets{0,T}\times\R^d\times\R^{d+1}\to\R^d\times\R^{d+1}$ satisfy for all
$t\in\hsbrackets{0,T}$, $x,y\in\R^d$, $z\in\R^{d+1}$, $w=\hsparen{w_1,w_2}\in\R\times\R^d$
with $w=\mathfrak C\hsparen{z}$ and $y=\hsparen{\grad[w_2]{\Phi}}\hsparen{t,x,w}$ that
\begin{equation}\llabel{coefficient}
 H_i\hsparen{t,x,z}=\hsparen[\Big]{y,\hsparen[\big]{\Phi\hsparen{t,x,w}-\hsparen{1-i}\hsinner{y,w_2},
 \hsparen{\grad[x]{\Phi}}\hsparen{t,x,w}+\hsparen{\partial_{w_1}\Phi}\hsparen{t,x,w}w_2}}\ifnocf.
\end{equation}
\cfload[.]
\startnewargseq
\argument{
 \lref{oracles};
 the fact that $\gamma$ is bijective;
 the countable product measure theorem;
}{that for all $\vartheta\in\Theta$, $m\in\N$, $k\in\hsset{1,2,\ldots,m}$ it holds that
$\xi_{m,k}^\vartheta=\xi_{k,k}^\vartheta$ and
\begin{equation}\llabel{seed-law}
 \hsparen{\hsparen{\hsparen{\xi_{1,1}^\upsilon,\xi_{2,2}^\upsilon,\ldots},\zeta^\upsilon}_{\upsilon\in\Theta}}_*\hsparen{\Prob}
 =\hsparen{\mathcal N\hsparen{0,1}^{\otimes\N}\otimes\operatorname{Unif}\hsparen{\hsbrackets{0,1}}}^{\otimes\Theta}\dott
\end{equation}}
\argument{
 \cref{def:analytic:heat-h.kernel}; \cref{set:oracle:spacetime.eq:spacetime:bounds};
 \lref{analytic-data}; \lref{regularization-constants};
 \lref{regularization}; \lref{seed-law};
 the assumption that $F_d\in C\hsparen{\hsbrackets{0,T}\times\R^d\times\R^{d+1},\R}$;
 the fact that for all $s\in\R$ with $s\ge4\hsparen{\lambda_1}^2$ it holds that $\chi\hsparen{s}=0$;
 the fact that for all $s\in\R$ it holds that
 $0\le\chi\hsparen{s}\le1$ and $\hsabs{\chi'\hsparen{s}}\le5\hsbrackets{8\hsparen{\lambda_1}^2}^{-1}$;
 the fact that for all $\beta\in\hsparen{\N_0}^d$ it holds that
 $\int_{\R^d}\hsabs{\hsparen{\partial^\beta\hsparen{\R^d\ni y\mapsto\mathrm e^{-\hsabs{y}^2}\in\R}}\hsparen{x}}\dd x<\infty$;
 the mean value theorem; the dominated convergence theorem;
}{that for all $t\in\hsbrackets{0,T}$, $\beta\in\hsparen{\N_0}^d$ it holds that
$0<\tau\le1$, $f\in C\hsparen{\hsbrackets{0,T}\times\R^d\times\R^{d+1},\R}$,
$\supnorm{f}_\infty\le\lambda_2$, $\lipconstant\hsparen{f\hsparen{t,\cdot,\cdot}}\le\lambda_3+L_2$,
$\Psi\in C^\infty\hsparen{\R^d,\R}$, $\supnorm{\Psi}_\infty\le G_0$,
$\lipconstant\hsparen{\Psi}\le G_1$, $\supnorm{\partial^\beta\Psi}_\infty<\infty$, and
\begin{equation}\llabel{smooth-data}
 \Psi=\heatP_{\tau^2/2}g_d
 \qquad\text{and}\qquad
 \Phi\hsparen{t,\cdot,\cdot}=\heatP_{\tau^2/2}\hsparen{f\hsparen{t,\cdot,\cdot}}\dott
\end{equation}}
\argument{
 \cref{set:oracle:spacetime.eq:spacetime:bounds}; \cref{set:oracle:spacetime.state-modulus};
 \lref{oracles}; \lref{analytic-data}; \lref{solutions}; \lref{regularization-constants}; \lref{regularization};
 \lref{gaussian-oracle}; \lref{coefficient}; \lref{seed-law}; \lref{smooth-data};
 the assumption that $T>0$;
 the assumption that for all $m\in\N$ it holds that $g_m\in C\hsparen{\R^m,\R}$ and
 $F_m\in C\hsparen{\hsbrackets{0,T}\times\R^m\times\R^{m+1},\R}$;
 the assumption that for all $i\in\hsset{1,2,3,4}$, $\omega\in\Omega$, $y\in D_{\hsparen{d,i}}$ it holds that
 $\varphi_{\hsparen{d,i}}\hsparen{\omega,y}=1$;
 the fact that $\hsparen{\Omega,\mathcal S,\Prob}$ is a probability space;
 \cref{prop:oracle:spacetime.continuity,prop:oracle:spacetime.smoothing,prop:oracle:spacetime.observations,prop:oracle:spacetime.regularized-solution,prop:oracle:spacetime.bias}
 in \cref{prop:oracle:spacetime}
 (applied with $T\curvearrowleft T$, $L_0\curvearrowleft L_0$, $L_1\curvearrowleft L_1$, $L_2\curvearrowleft L_2$,
 $G_0\curvearrowleft G_0$, $G_1\curvearrowleft G_1$, $\hsparen{K_R}_{R\in\R}\curvearrowleft\hsparen{K_R}_{R\in\R}$,
 $\hsparen{g_m}_{m\in\N}\curvearrowleft\hsparen{g_m}_{m\in\N}$, $\hsparen{F_m}_{m\in\N}\curvearrowleft\hsparen{F_m}_{m\in\N}$,
 $\hsparen{\Omega,\mathcal A,\Prob}\curvearrowleft\hsparen{\Omega,\mathcal S,\Prob}$,
 $d\curvearrowleft d$, $\delta_1\curvearrowleft\tau$, $\delta_2\curvearrowleft\tau$, $u\curvearrowleft u_d$,
 $\lambda_1\curvearrowleft\lambda_1$, $\lambda_2\curvearrowleft\lambda_2$,
 $\lambda_3\curvearrowleft\lambda_3$, $\lambda_4\curvearrowleft\lambda_3+L_2$,
 $a\curvearrowleft a$, $\chi\curvearrowleft\chi$, $f\curvearrowleft f$,
 $\xi_1\curvearrowleft\xi_d^{\hsparen{1}}$, $\xi_2\curvearrowleft\xi_{d+1}^{\hsparen{2}}$, $\xi_3\curvearrowleft\xi_d^{\hsparen{3}}$,
 $\hsparen{\mathcal G_j}_{j\in\N}\curvearrowleft\hsparen{\xi_{2d+1}^{\hsparen{4,j}}}_{j\in\N}$,
 $\Phi\curvearrowleft\Phi$, $\varphi\curvearrowleft\Psi$, $\rho\curvearrowleft\rho$, $\kappa\curvearrowleft\kappa$,
 $c\curvearrowleft B$, $\mathfrak C\curvearrowleft\mathfrak C$, $\hsparen{H_i}_{i\in\R}\curvearrowleft\hsparen{H_i}_{i\in\R}$,
 $U_1\curvearrowleft\N$, $U_2\curvearrowleft D_{\hsparen{d,4}}$,
 $\mathbf F_1\curvearrowleft\coord{\mathbf D}{4}$, $\mathbf F_2\curvearrowleft\phi_{\hsparen{d,4}}$,
 $\mathsf u_1\curvearrowleft\coord{\mathbf D}{5}$, $\mathsf u_2\curvearrowleft\varphi_{\hsparen{d,4}}$,
 $\mathcal D\curvearrowleft\hsparen{\mathbf D,\coord{\mathcal D_d}{4}}$
 in the notation of \cref{prop:oracle:spacetime});
 Jensen's inequality;
}{that there exists $v\in C\hsparen{\hsbrackets{0,T}\times\R^d,\R}$ which satisfies that for all
$t\in\hsbrackets{0,T}$, $x\in\R^d$, $\beta\in\hsparen{\N_0}^{2d+1}$ it holds that
$v$ is a \mildsolution\ solution of $\hsparen{\Phi,\Psi}$, that
$\Phi\in C\hsparen{\hsbrackets{0,T}\times\R^d\times\R^{d+1},\R}$,
that $\Phi\hsparen{t,\cdot,\cdot}\in C^\infty\hsparen{\R^{2d+1},\R}$,
that $\sup_{s\in\hsbrackets{0,T}}\supnorm{\partial^\beta\hsbrackets{\Phi\hsparen{s,\cdot,\cdot}}}_\infty<\infty$,
that $\supnorm{\Phi}_\infty\le\lambda_2$, that $\lipconstant\hsparen{\Phi\hsparen{t,x,\cdot}}\le\lambda_3$,
that $\lipconstant\hsparen{H_0\hsparen{t,x,\cdot}}\le B\hsparen{1+\kappa}$, and that
\begin{equation}\llabel{auxiliary-bias}
 \supnorm{v\hsparen{T,\cdot}-u_d\hsparen{T,\cdot}}_\infty
 \le \mathrm e^{\lambda_3 T}\tau\hsparen{G_1\sqrt d+T\hsparen{\lambda_3+L_2}\sqrt{2d+1}}\le\frac{\varepsilon}{8}\dott
\end{equation}}
In the following let
$\mathbf w_j=\hsparen{\mathbf w_j\hsparen{t,x}}_{\hsparen{t,x}\in\hsbrackets{0,T}\times\R^d}
\colon\hsbrackets{0,T}\times\R^d\to\R$, $j\in\N_0$,
$\mathbf z_j\colon\hsbrackets{0,T}\times\R^d\to\R^{d+1}$, $j\in\N_0$,
$\psi_j=\hsparen{\psi_j\hsparen{t,x}}_{\hsparen{t,x}\in\hsbrackets{0,T}\times\R^d}\colon\hsbrackets{0,T}\times\R^d\to\R$, $j\in\N_0$, and
$\Xi_j\colon\hsbrackets{0,T}\times\R^d\to\R^{d+1}$, $j\in\N_0$, satisfy for all $j\in\N_0$, $t\in\hsbrackets{0,T}$ that
$\mathbf w_0=0$, $\mathbf z_j=\hsparen{\mathbf w_j,\grad[x]{\mathbf w_j}}$, $\psi_j\hsparen{t,\cdot}=\Phi\hsparen{t,\cdot,\mathbf z_j\hsparen{t,\cdot}}$,
$\Xi_j=\hsparen{\psi_j,\grad[x]{\psi_j}}$, and
\begin{equation}\llabel{picard}
 \mathbf w_{j+1}\hsparen{t,\cdot}=\heatP_t\Psi+\int_0^t\heatP_{t-s}\psi_j\hsparen{s,\cdot}\dd s\ifnocf.
\end{equation}
\cfload[.]
\startnewargseq
\argument{
 \lref{regularization}; \lref{smooth-data}; \lref{auxiliary-bias}; \lref{picard};
 the chain rule; the dominated convergence theorem;
}{that for all $j\in\N_0$, $\beta\in\hsparen{\N_0}^d$, $t\in\hsbrackets{0,T}$ it holds that
$\mathbf z_j,\Xi_j\in C\hsparen{\hsbrackets{0,T}\times\R^d,\R^{d+1}}$,
$\mathbf w_j\hsparen{t,\cdot},\psi_j\hsparen{t,\cdot}\in C^\infty\hsparen{\R^d,\R}$,
$\sup_{s\in\hsbrackets{0,T}}\hsparen{\supnorm{\partial^\beta\hsbrackets{\mathbf w_j\hsparen{s,\cdot}}}_\infty+
\supnorm{\partial^\beta\hsbrackets{\psi_j\hsparen{s,\cdot}}}_\infty}<\infty$, and
\begin{equation}\llabel{pair}
 \mathbf z_{j+1}\hsparen{t,\cdot}=\heatP_t\hsparen{\Psi,\grad{\Psi}}+
 \int_0^t\heatP_{t-s}\Xi_j\hsparen{s,\cdot}\dd s\dott
\end{equation}}
\argument{
 \lref{regularization-constants}; \lref{moment-constants}; \lref{depth}; \lref{smooth-data}; \lref{auxiliary-bias}; \lref{picard}; \lref{pair};
 the fact that $v$ is a \mildsolution\ solution of $\hsparen{\Phi,\Psi}$;
 \cref{lem:analytic:picard-h.radius,lem:analytic:picard-h.factorial} in \cref{lem:analytic:picard-h}
 (applied for every $t\in\hsbrackets{0,T}$, $x\in\R^d$ with $d\curvearrowleft d$, $T\curvearrowleft T$,
 $L_1\curvearrowleft\lambda_2$, $L_2\curvearrowleft\lambda_3$, $L_3\curvearrowleft G_0$, $L_4\curvearrowleft G_1$,
 $R\curvearrowleft\hsbrackets{\hsparen{G_0+T\lambda_2}^2+\hsparen{G_1+2\lambda_2\hsparen{T/\pi}^{1/2}}^2}^{1/2}$,
 $A\curvearrowleft \alpha_3$, $t\curvearrowleft t$, $x\curvearrowleft x$, $\Phi\curvearrowleft\Phi$, $g\curvearrowleft\Psi$,
 $u\curvearrowleft v$, $\hsparen{v_j}_{j\in\N_0}\curvearrowleft\hsparen{\mathbf w_j}_{j\in\N_0}$ in the notation of \cref{lem:analytic:picard-h});
 the triangle inequality;
}{that for all $j\in\N_0$, $t\in\hsbrackets{0,T}$, $x\in\R^d$ it holds that
\begin{equation}\llabel{bias}
 \hsabs{\mathbf z_j\hsparen{t,x}}\le\rho
 \qquad\text{and}\qquad
 \hsabs{\mathbf w_n\hsparen{T,x}-u_d\hsparen{T,x}}\le\frac{\varepsilon}{4}\dott
\end{equation}}
\argument{
 \lref{coefficient}; \lref{picard}; \lref{pair}; \lref{bias};
 the chain rule; Schwarz's theorem;
}{that for all $j\in\N_0$, $s\in\hsbrackets{0,T}$, $x,y\in\R^d$, $\mathbf v\in\R^{d+1}$
with $\hsparen{y,\mathbf v}=H_0\hsparen{s,x,\mathbf z_j\hsparen{s,x}}$ it holds that
\cfadd{def:rec:directional}
\begin{equation}\llabel{flux}
 \mathbf v+\hsparen{\mathbb{D}_y\hsbrackets{\mathbf z_j\hsparen{s,\cdot}}}\hsparen{x}
 =\Xi_j\hsparen{s,x}\dott
\end{equation}}
In the following for every $m\in\N$, $\vartheta\in\Theta$ let
$\mathcal A_m^\vartheta\colon C\hsparen{\R^m,\R}\times\R^m\times\Omega\to\R^{m+1}$
satisfy for all $\mathfrak g\in C\hsparen{\R^m,\R}$, $y\in\R^m$ that
\begin{equation}\llabel{pairs}
 \mathcal A_m^\vartheta\hsparen{\mathfrak g,y}
 =\frac1{4m+8}\sum_{k=1}^{2m+4}\sum_{i\in\hsset{-1,1}}
 \mathfrak g\hsparen{y+i\tau\xi_m^{\vartheta\mathbin{\tupleconcat}\hsparen{k}}}
 \hsparen[\bigg]{1,\frac{i\xi_m^{\vartheta\mathbin{\tupleconcat}\hsparen{k}}}{\tau}},
\end{equation}
and for every $\vartheta\in\Theta$ let
$\mathcal H^\vartheta\colon\hsbrackets{0,T}\times\R^d\times\R^{d+1}\times\Omega\to\R^d\times\R^{d+1}$
satisfy for all $t\in\hsbrackets{0,T}$, $x\in\R^d$, $z\in\R^{d+1}$, $w=\hsparen{w_1,w_2}\in\R\times\R^d$,
$r,S\in\R^\Omega$, $\mathbf P,\mathbf p\in\hsparen{\R^d}^\Omega$
with $w=\mathfrak C\hsparen{z}$ and
$\hsparen{r,\mathbf P,S,\mathbf p}=\mathcal A_{2d+1}^\vartheta\hsparen{f\hsparen{t,\cdot,\cdot},\hsparen{x,w}}$ that
\begin{equation}\llabel{observers}
 \mathcal H^\vartheta\hsparen{t,x,z}
 =\hsparen[\big]{\mathbf p,\hsparen{r-\hsinner{\mathbf p,w_2},\mathbf P+Sw_2}}\ifnocf.
\end{equation}
\cfload[.]
\startnewargseq
\argument{
 \cref{def:analytic:heat-h.kernel}; \lref{seed-law}; \lref{smooth-data}; \lref{pairs};
 \cref{lem:oracle:symmetric.means,lem:oracle:symmetric.moment,lem:oracle:symmetric.boundedness} in \cref{lem:oracle:symmetric}
 (applied for every $m\in\N$, $\vartheta\in\Theta$, $k\in\hsset{1,2,\ldots,2m+4}$, $y\in\R^m$
 and every bounded Lipschitz continuous $\mathfrak g\colon\R^m\to\R$ with
 $d\curvearrowleft m$, $L\curvearrowleft\lipconstant\hsparen{\mathfrak g}$, $s\curvearrowleft\tau$, $w\curvearrowleft y$,
 $f\curvearrowleft \mathfrak g$, $\hsparen{\Omega,\mathcal A,\Prob}\curvearrowleft\hsparen{\Omega,\mathcal S,\Prob}$,
 $G\curvearrowleft\xi_m^{\vartheta\mathbin{\tupleconcat}\hsparen{k}}$,
 $\Phi\curvearrowleft\heatP_{\tau^2/2}\mathfrak g$,
 $U\curvearrowleft2^{-1}\sum_{i\in\hsset{-1,1}}\mathfrak g\hsparen{y+i\tau\xi_m^{\vartheta\mathbin{\tupleconcat}\hsparen{k}}}$,
 $V\curvearrowleft\hsparen{2\tau}^{-1}\sum_{i\in\hsset{-1,1}}i\xi_m^{\vartheta\mathbin{\tupleconcat}\hsparen{k}}\mathfrak g\hsparen{y+i\tau\xi_m^{\vartheta\mathbin{\tupleconcat}\hsparen{k}}}$
 in the notation of \cref{lem:oracle:symmetric});
 the Pythagorean theorem;
}{that for all $m\in\N$, $\vartheta\in\Theta$, $y\in\R^m$, $\mathfrak g\in C\hsparen{\R^m,\R}$
with $\supnorm{\mathfrak g}_\infty+\lipconstant\hsparen{\mathfrak g}<\infty$ it holds that
$\E\hsbrackets{\mathcal A_m^\vartheta\hsparen{\mathfrak g,y}}
=\hsparen{\hsparen{\heatP_{\tau^2/2}\mathfrak g}\hsparen{y},
\hsparen{\grad{\hsparen{\heatP_{\tau^2/2}\mathfrak g}}}\hsparen{y}}$ and
\begin{equation}\llabel{variance}
 \E\hsbrackets{\hsabs{\mathcal A_m^\vartheta\hsparen{\mathfrak g,y}}^2}
 \le\supnorm{\mathfrak g}_\infty^2+\hsabs{\hsparen{\grad{\hsparen{\heatP_{\tau^2/2}\mathfrak g}}}\hsparen{y}}^2
 +\hsparen{\lipconstant\hsparen{\mathfrak g}}^2
 \le\supnorm{\mathfrak g}_\infty^2+2\hsparen{\lipconstant\hsparen{\mathfrak g}}^2\dott
\end{equation}}
\argument{
 \cref{set:oracle:spacetime.eq:spacetime:bounds};
 \lref{regularization-constants}; \lref{regularization}; \lref{coefficient}; \lref{seed-law}; \lref{smooth-data};
 \lref{auxiliary-bias}; \lref{observers}; \lref{variance};
 the assumption that $g_d\in C\hsparen{\R^d,\R}$;
 the fact that $\supnorm{\mathfrak C}_\infty\le\rho$;
 the triangle inequality;
}{that for all $\vartheta\in\Theta$, $t\in\hsbrackets{0,T}$, $x\in\R^d$, $z\in\R^{d+1}$ it holds that
$\E\hsbrackets{\mathcal A_d^\vartheta\hsparen{g_d,x}}=\hsparen{\Psi\hsparen{x},\hsparen{\grad{\Psi}}\hsparen{x}}$,
$\E\hsbrackets{\mathcal H^\vartheta\hsparen{t,x,z}}=H_0\hsparen{t,x,z}$,
$\LpNorm{\mathcal A_d^\vartheta\hsparen{g_d,x}}_{L^2\hsparen{\Prob;\R^{d+1}}}\le G_0+2G_1$, and
\begin{equation}\llabel{observer-bounds}
 \LpNorm{\mathcal H^\vartheta\hsparen{t,x,z}}_{L^2\hsparen{\Prob;\R^d\times\R^{d+1}}}
 \le2\hsparen{1+\rho}\hsparen{\lambda_2+2\hsparen{\lambda_3+L_2}}\le B\dott
\end{equation}}
In the following let $q\in\mathbb Q\cap\hsbrackets{1/2-\hsparen{16n}^{-1}\alpha_1,1/2-\hsparen{32n}^{-1}\alpha_1}$,
for every $j\in\hsset{1,2,\ldots,n}$ let $R_j\in\N$ satisfy
\begin{equation}\llabel{replicas}
 R_j=\hsceil[\Bigg]{\hsbrackets{24\hsparen{1+\kappa}\alpha_6+6}^{\hsparen{2n-\alpha_1 j}/\hsparen{n-\alpha_1 j}}
 \hsparen[\bigg]{\frac{8\mathrm e^2 n}{\alpha_1\ln 2}}^{n/\hsparen{n-\alpha_1 j}}},
\end{equation}
for every $\vartheta\in\Theta$, $i\in\N$ let $J_i^\vartheta\colon\Omega\to\N_0$ satisfy
\begin{equation}\llabel{random-level}
 J_i^\vartheta=\sum_{k=1}^\infty\mathbf1_{\hsopenclosed{0,q^k}}\hsparen{\zeta^{\vartheta\mathbin{\tupleconcat}\hsparen{1,i}}},
\end{equation}
and for every $\vartheta\in\Theta$ let
$\mathfrak a^\vartheta\colon\Omega\to\hsparen{0,1}$ and $\mathfrak b^\vartheta\colon\Omega\to\hsparen{0,1}$
satisfy for all $\omega\in\Omega$, $x,y\in\R$ with $\hsparen{x,y}=\xi_2^{\vartheta\mathbin{\tupleconcat}\hsparen{0,2}}\hsparen{\omega}$ that
\begin{equation}\llabel{arcsine}
 \hsparen{\mathfrak a^\vartheta\hsparen{\omega},\mathfrak b^\vartheta\hsparen{\omega}}
 =\begin{cases}
 \hsparen[\Big]{\frac35,\frac45}&\colon xy\hsparen{x^2-y^2}=0\\
 \frac{\hsparen{\hsabs{x^2-y^2},2\hsabs{xy}}}{x^2+y^2}&\colon xy\hsparen{x^2-y^2}\ne0\ifnocf.
 \end{cases}
\end{equation}
\cfload[.]
\startnewargseq
\argument{
 \lref{seed-law}; \lref{random-level}; \lref{arcsine};
 the fact that $0<q<1/2$;
 the fact that for all $\vartheta\in\Theta$ it holds that
 $\Prob\hsparen{\xi_{2,1}^{\vartheta\mathbin{\tupleconcat}\hsparen{0,2}}\xi_{2,2}^{\vartheta\mathbin{\tupleconcat}\hsparen{0,2}}=0}
 +\Prob\hsparen{\hsabs{\xi_{2,1}^{\vartheta\mathbin{\tupleconcat}\hsparen{0,2}}}=\hsabs{\xi_{2,2}^{\vartheta\mathbin{\tupleconcat}\hsparen{0,2}}}}=0$;
 the change of variables formula;
}{that for all $\vartheta\in\Theta$, $i\in\N$, $k\in\N_0$ it holds that
\begin{equation}\llabel{sampling-laws}
 \Prob\hsparen{J_i^\vartheta=k}=\hsparen{1-q}q^k
 \qquad\text{and}\qquad
 \hsparen{\mathfrak a^\vartheta}^2+\hsparen{\mathfrak b^\vartheta}^2=1
\end{equation}
and that for all $\vartheta\in\Theta$, $E\in\mathcal B\hsparen{\R}$ it holds that
\begin{equation}\llabel{time-law}
 \Prob\hsparen{\hsparen{\mathfrak a^\vartheta}^2\in E}
 =\frac1{2\pi}\int_0^{2\pi}\mathbf1_E\hsparen{\cos^2\hsparen{2s}}\dd s
 =\int_{E\cap\hsparen{0,1}}\frac{\dd s}{\pi\sqrt{s\hsparen{1-s}}}
 =\operatorname{Beta}\hsparen[\Big]{\frac12,\frac12}\hsparen{E}\dott
\end{equation}}
In the following for every $\vartheta\in\Theta$ let
$\mathcal F^\vartheta=\sigma\hsparen{\xi_m^{\vartheta\mathbin{\tupleconcat}\beta},\zeta^{\vartheta\mathbin{\tupleconcat}\beta}
\colon m\in\N,\,\beta\in\hsset{\varnothing}\cup\Theta}$ \cfload.
\startnewargseq
\argument{
 \lref{seed-law};
 the product measure theorem;
}{that for all $m\in\N$, $\hsparen{\vartheta_1,\vartheta_2,\ldots,\vartheta_m}\in\Theta^m$,
$\hsparen{\mathscr E_1,\mathscr E_2,\ldots,\mathscr E_m}\in\prod_{j=1}^m\mathcal F^{\vartheta_j}$
with $\forall\,i,j\in\hsset{1,2,\ldots,m}\colon
\hsparen[\big]{\forall\,\beta\in\hsset{\varnothing}\cup\Theta\colon
\hsbrackets{\hsparen{i=j}\lor\hsparen{\vartheta_i\ne\vartheta_j\mathbin{\tupleconcat}\beta}}}$ it holds that
\begin{equation}\llabel{disjoint-addresses}
 \Prob\hsparen[\big]{\cap_{j=1}^m\mathscr E_j}=\prod_{j=1}^m\Prob\hsparen{\mathscr E_j}\dott
\end{equation}}
In the following for every $\vartheta\in\Theta$ let
$Y_0^\vartheta\colon\hsopenclosed{0,T}\times\R^d\times\hsparen{\R\times\R^d}\times\Omega\to\R^{d+1}$ and
$W_0^\vartheta\colon\Omega\to\N$ satisfy
\begin{equation}\llabel{initial-state}
 Y_0^\vartheta=0\qquad\text{and}\qquad W_0^\vartheta=1\ifnocf.
\end{equation}
\cfload[.]
In the following for every $j\in\hsset{1,2,\ldots,n}$, $\vartheta\in\Theta$ let
$I_j^\vartheta\colon\Omega\to\mathcal P\hsparen{\N\times\N_0\times\hsset{0,1}}$
satisfy for all $\omega\in\Omega$ that
\begin{equation}\llabel{indices}
 I_j^\vartheta\hsparen{\omega}
 =\hsset{\hsparen{i,\ell,\varsigma}\in\hsset{1,2,\ldots,R_j}\times\N_0\times\hsset{0,1}\colon
 \ell+\varsigma=J_i^\vartheta\hsparen{\omega}}
\end{equation}
and let $W_j^\vartheta\colon\Omega\to\N$ satisfy
\begin{equation}\llabel{tree}
 W_j^\vartheta=1+W_{j-1}^{\vartheta\mathbin{\tupleconcat}\hsparen{2}}+
 \sum_{\hsparen{i,\ell,\varsigma}\in I_j^\vartheta}\sum_{l=1}^{2^\ell}W_{j-1}^{\vartheta\mathbin{\tupleconcat}\hsparen{4,i,\ell,\varsigma,l}}\ifnocf.
\end{equation}
\cfload[.]
In the following for every $j\in\hsset{1,2,\ldots,n}$, $\vartheta\in\Theta$, $i\in\hsset{1,2,\ldots,R_j}$,
$\ell\in\N_0$, $\varsigma\in\hsset{0,1}$ let
$X_{j,i,\ell,\varsigma}^\vartheta\colon\hsopenclosed{0,T}\times\R^d\times\Omega\to\R^{d+1}$ and
$P_{j,i,\ell,\varsigma}^\vartheta\colon\hsopenclosed{0,T}\times\R^d\times\Omega\to\R^d\times\R^{d+1}$
satisfy for all $s\in\hsopenclosed{0,T}$, $y\in\R^d$ that
\begin{equation}\llabel{inputs}
 X_{j,i,\ell,\varsigma}^\vartheta\hsparen{s,y}
 =2^{-\ell}\sum_{k=1}^{2^\ell}Y_{j-1}^{\vartheta\mathbin{\tupleconcat}\hsparen{4,i,\ell,\varsigma,k}}\hsparen{s,y,\hsparen{1,0}}
\end{equation}
\begin{equation}\llabel{level}
 \text{and}\qquad
 P_{j,i,\ell,\varsigma}^\vartheta\hsparen{s,y}
 =2^{-\ell}\sum_{k=1}^{2^\ell}
 \mathcal H^{\vartheta\mathbin{\tupleconcat}\hsparen{3,i,\ell,\varsigma,k}}\hsparen{s,y,X_{j,i,\ell,\varsigma}^\vartheta\hsparen{s,y}}\ifnocf.
\end{equation}
\cfload[.]
In the following for every $j\in\hsset{1,2,\ldots,n}$, $\vartheta\in\Theta$ let
$\mathfrak B_j^\vartheta\colon\hsopenclosed{0,T}\times\R^d\times\Omega\to\R^d$,
$\mathfrak D_j^\vartheta\colon\hsopenclosed{0,T}\times\R^d\times\Omega\to\R^{d+1}$, and
$\mathfrak{Z}_j^\vartheta\colon\hsopenclosed{0,T}\times\R^d\times\Omega\to\R^{d+1}$
satisfy for all $s\in\hsopenclosed{0,T}$, $y\in\R^d$ that
\begin{equation}\llabel{sample}
 \hsparen{\mathfrak B_j^\vartheta\hsparen{s,y},\mathfrak D_j^\vartheta\hsparen{s,y}}
 =\sum_{\hsparen{i,\ell,\varsigma}\in I_j^\vartheta}
 \frac{\hsparen{-1}^{\varsigma}P_{j,i,\ell,\varsigma}^\vartheta\hsparen{s,y}}{R_j\hsparen{1-q}q^{\ell+\varsigma}}
\end{equation}
\begin{equation}\llabel{source}
 \text{and}\qquad
 \mathfrak{Z}_j^\vartheta\hsparen{s,y}=\sqrt s\,\mathfrak D_j^\vartheta\hsparen{s,y}
 +Y_{j-1}^{\vartheta\mathbin{\tupleconcat}\hsparen{2}}\hsparen{s,y,\hsparen{0,\mathfrak B_j^\vartheta\hsparen{s,y}}}
\end{equation}
and let $Y_j^\vartheta\colon\hsopenclosed{0,T}\times\R^d\times\hsparen{\R\times\R^d}\times\Omega\to\R^{d+1}$
satisfy for all $t\in\hsopenclosed{0,T}$, $x\in\R^d$, $w=\hsparen{w_1,w_2}\in\R\times\R^d$,
$\mathbf G,\mathbf H\in\hsparen{\R^d}^\Omega$
with $\mathbf G=\xi_d^{\vartheta\mathbin{\tupleconcat}\hsparen{0,1}}$ and
$\mathbf H=\xi_d^{\vartheta\mathbin{\tupleconcat}\hsparen{0,3}}$ that
\begin{equation}\llabel{state}
 \begin{split}
 Y_j^\vartheta\hsparen{t,x,w}
 &=\frac12\sum_{i\in\hsset{-1,1}}\hsparen[\bigg]{w_1+\frac{i\hsinner{w_2,\mathbf H}}{\sqrt2}}
 \mathcal A_d^{\vartheta\mathbin{\tupleconcat}\hsparen{0,4}}\hsparen{g_d,x+i\sqrt{2t}\,\mathbf H}\\
 &\quad+\pi\sqrt t\,\hsparen[\bigg]{w_1\mathfrak b^\vartheta+\frac{\hsinner{w_2,\mathbf G}}{\sqrt2}}
 \mathfrak{Z}_j^\vartheta\hsparen{t\hsparen{\mathfrak a^\vartheta}^2,x+\sqrt{2t}\,\mathfrak b^\vartheta\mathbf G}\ifnocf.
 \end{split}
\end{equation}
\cfload[.]
\startnewargseq
\argument{
 \lref{seed-law}; \lref{smooth-data}; \lref{pairs}; \lref{observers}; \lref{random-level}; \lref{arcsine}; \lref{sampling-laws};
 \lref{initial-state}; \lref{indices}; \lref{tree}; \lref{inputs}; \lref{level}; \lref{sample}; \lref{source}; \lref{state};
 the assumption that $g_d\in C\hsparen{\R^d,\R}$;
}{that for all $j\in\hsset{0,1,\ldots,n}$, $\vartheta,\upsilon\in\Theta$,
$t\in\hsopenclosed{0,T}$, $x\in\R^d$, $w\in\R\times\R^d$, $E\in\mathcal B\hsparen{\R^{d+1}\times\N}$
it holds that
\begin{equation}\llabel{tree-measurability}
 \hsset{\hsparen{s,y,b,\omega}\in\hsopenclosed{0,T}\times\R^{2d+1}\times\Omega\colon
 \hsparen{Y_j^\vartheta\hsparen{s,y,b,\omega},W_j^\vartheta\hsparen{\omega}}\in E}
 \in\mathcal B\hsparen{\hsopenclosed{0,T}\times\R^{2d+1}}\otimes\mathcal F^\vartheta
\end{equation}
\begin{equation}\llabel{tree-law}
 \text{and}\qquad
 \hsparen{Y_j^\vartheta\hsparen{t,x,w},W_j^\vartheta}_*\hsparen{\Prob}
 =\hsparen{Y_j^{\upsilon}\hsparen{t,x,w},W_j^{\upsilon}}_*\hsparen{\Prob}\dott
\end{equation}}
\argument{
 \lref{moment-constants}; \lref{accuracy-exponent}; \lref{depth}; \lref{replicas}; \lref{sampling-laws}; \lref{indices};
 the fact that $16n\hsparen{1-2q}\ge\alpha_1$;
 the fact that for all $j\in\hsset{1,2,\ldots,n}$ it holds that
 $1<2-\alpha_1\le2-\alpha_1 j/n<2-\alpha_1\hsparen{j-1}/n\le2$ and
 $2-\alpha_1 j/n\le\alpha_2\hsparen{1-\alpha_1 j/n}$;
}{that for all $j\in\hsset{1,2,\ldots,n}$, $\vartheta\in\Theta$ it holds that
\begin{equation}\llabel{calls}
 \begin{split}
 \E\hsbrackets[\Bigg]{\sum_{\hsparen{i,\ell,\varsigma}\in I_j^\vartheta}2^\ell}
 &=R_j\hsparen{1-q}\sum_{l=0}^\infty q^l\hsparen{2^l+\mathbf1_{\N}\hsparen{l}2^{l-1}}
 =\frac{R_j\hsparen{1-q^2}}{1-2q}\\
 &\le\frac{16nR_j}{\alpha_1}\le\frac{32n}{\alpha_1}\hsbrackets{24\hsparen{1+\hsparen{1+\kappa}\alpha_6}}^{\alpha_2}
 \hsparen[\bigg]{\frac{8\mathrm e^2 n}{\alpha_1\ln2}}^{\alpha_2-1}\le \alpha_7 n^{\alpha_2}\dott
 \end{split}
\end{equation}}
We claim that for all $j\in\hsset{0,1,\ldots,n}$, $\vartheta\in\Theta$, $t\in\hsopenclosed{0,T}$, $x\in\R^d$,
$w=\hsparen{w_1,w_2}\in\R\times\R^d$ it holds that
$\E\hsbrackets{W_j^\vartheta}\le\hsbrackets{\hsparen{3+\alpha_7}n^{\alpha_2}}^j$,
\begin{equation}\llabel{induction}
 \E\hsbrackets{Y_j^\vartheta\hsparen{t,x,w}}=w_1\mathbf z_j\hsparen{t,x}
 +\sqrt t\,\hsparen{\mathbb{D}_{w_2}\hsbrackets{\mathbf z_j\hsparen{t,\cdot}}}\hsparen{x},
\end{equation}
\begin{equation}\llabel{induction-moments}
 \text{and}\qquad
 \LpNorm{Y_j^\vartheta\hsparen{t,x,w}}_{L^{2-\alpha_1 j/n}\hsparen{\Prob;\R^{d+1}}}
 \le\hsparen{\hsabs{w_1}+\hsabs{w_2}}\alpha_5\mathrm e^{\alpha_4 t}.
\end{equation}
We now prove \lref{induction,induction-moments} by induction on $j\in\hsset{0,1,\ldots,n}$.
For the base case $j=0$:
\startnewargseq
\argument{
 \lref{moment-constants}; \lref{picard}; \lref{initial-state};
}{that for all $\vartheta\in\Theta$, $t\in\hsopenclosed{0,T}$, $x\in\R^d$, $w=\hsparen{w_1,w_2}\in\R\times\R^d$ it holds that
$\E\hsbrackets{W_0^\vartheta}=1$, $\LpNorm{Y_0^\vartheta\hsparen{t,x,w}}_{L^2\hsparen{\Prob;\R^{d+1}}}=0$, and
\begin{equation}\llabel{base}
 \E\hsbrackets{Y_0^\vartheta\hsparen{t,x,w}}=0=w_1\mathbf z_0\hsparen{t,x}
 +\sqrt t\,\hsparen{\mathbb{D}_{w_2}\hsbrackets{\mathbf z_0\hsparen{t,\cdot}}}\hsparen{x}\dott
\end{equation}}
This proves \lref{induction,induction-moments} in the base case $j=0$.
For the induction step we assume that there exists $k\in\hsset{0,1,\ldots,n-1}$ which satisfies for all
$\vartheta\in\Theta$, $t\in\hsopenclosed{0,T}$, $x\in\R^d$, $w=\hsparen{w_1,w_2}\in\R\times\R^d$ that
$\E\hsbrackets{W_k^\vartheta}\le\hsbrackets{\hsparen{3+\alpha_7}n^{\alpha_2}}^k$,
$\E\hsbrackets{Y_k^\vartheta\hsparen{t,x,w}}=w_1\mathbf z_k\hsparen{t,x}
+\sqrt t\,\hsparen{\mathbb{D}_{w_2}\hsbrackets{\mathbf z_k\hsparen{t,\cdot}}}\hsparen{x}$, and
\begin{equation}\llabel{hypothesis}
 \LpNorm{Y_k^\vartheta\hsparen{t,x,w}}_{L^{2-\alpha_1 k/n}\hsparen{\Prob;\R^{d+1}}}
 \le\hsparen{\hsabs{w_1}+\hsabs{w_2}}\alpha_5\mathrm e^{\alpha_4 t}.
\end{equation}
In the following let $\mathbb L=\hsset{1,2,\ldots,R_{k+1}}$,
$\mathbb I=\N_0\times\hsset{0,1}\times\mathbb L$, and
$\mathbb J=\hsset{\hsparen{\ell,l,\varsigma}\in\N_0\times\N\times\hsset{0,1}\colon l\le2^\ell}$ \cfload.
\startnewargseq
\argument{
 \lref{moment-constants}; \lref{accuracy-exponent}; \lref{depth}; \lref{seed-law}; \lref{smooth-data};
 \lref{auxiliary-bias}; \lref{pairs}; \lref{observers};
 \lref{observer-bounds}; \lref{replicas}; \lref{random-level};
 \lref{sampling-laws}; \lref{disjoint-addresses}; \lref{indices}; \lref{inputs}; \lref{level}; \lref{sample}; \lref{tree-measurability}; \lref{tree-law}; \lref{hypothesis};
 the fact that $q\in\mathbb Q\cap\hsbrackets{1/2-\hsparen{8n}^{-1}\alpha_1,1/2-\hsparen{32n}^{-1}\alpha_1}$;
 the fact that for all $x\in\R^d$, $y\in\R^{d+1}$ it holds that
 $\hsabs{x\mathbin{\tupleconcat}y}^2=\hsabs{x}^2+\hsabs{y}^2$;
 \cref{lem:sample:modulus.output,lem:sample:modulus.moment} in \cref{lem:sample:modulus}
 (applied for every $\vartheta\in\Theta$, $s\in\hsopenclosed{0,T}$, $y\in\R^d$ with
 $\hsparen{\Omega,\mathcal S,\Prob}\curvearrowleft\hsparen{\Omega,\mathcal S,\Prob}$,
 $d\curvearrowleft d+1$, $\mathfrak d\curvearrowleft2d+1$, $\theta\curvearrowleft\alpha_1$, $n\curvearrowleft n$,
 $j\curvearrowleft k+1$, $q\curvearrowleft q$, $\mathcal R\curvearrowleft R_{k+1}$,
 $\mathscr A\curvearrowleft B$, $L\curvearrowleft B\hsparen{1+\kappa}$, $M\curvearrowleft \alpha_6$,
 $\hsparen{\mathfrak p_l}_{l=0}^n\curvearrowleft\hsparen{2-\alpha_1 l/n}_{l=0}^n$,
 $\mathfrak B\curvearrowleft B\hsbrackets{12\hsparen{1+\kappa}\alpha_6+3}
 \hsparen{8\mathrm e^2n\hsbrackets{\alpha_1\ln 2}^{-1}}^{n/\hsparen{2n-\alpha_1\hsparen{k+1}}}$,
 $\hsparen{\mathcal J_i}_{i\in\N}\curvearrowleft\hsparen{J_i^\vartheta}_{i\in\N}$,
 $\hsparen{\mathcal G_{\ell,\varsigma,i}}_{\hsparen{\ell,\varsigma,i}\in\mathbb I}\curvearrowleft\allowbreak\hsparen{\mathcal F^{\vartheta\mathbin{\tupleconcat}\hsparen{3,i}}}_{\hsparen{\ell,\varsigma,i}\in\mathbb I}$,
 $X\curvearrowleft Y_k^{\vartheta\mathbin{\tupleconcat}\hsparen{4,1,0,0,1}}\hsparen{s,y,\hsparen{1,0}}$,
 $\hsparen{\mathcal Z_{\ell,l,\varsigma,i}}_{\hsparen{\ell,l,\varsigma,i}\in\mathbb J\times\mathbb L}\curvearrowleft\allowbreak
 \hsparen{Y_k^{\vartheta\mathbin{\tupleconcat}\hsparen{4,i,\ell,\varsigma,l}}\hsparen{s,y,\hsparen{1,0}}}_{\hsparen{\ell,l,\varsigma,i}\in\mathbb J\times\mathbb L}$,
 $\mathcal H\curvearrowleft\mathcal H^{\vartheta\mathbin{\tupleconcat}\hsparen{3,1,0,0,1}}\hsparen{s,y,\cdot,\cdot}$,
 $\hsparen{\mathsf H_{\ell,l,\varsigma,i}}_{\hsparen{\ell,l,\varsigma,i}\in\mathbb J\times\mathbb L}\curvearrowleft\allowbreak
 \hsparen{\mathcal H^{\vartheta\mathbin{\tupleconcat}\hsparen{3,i,\ell,\varsigma,l}}\hsparen{s,y,\cdot,\cdot}}_{\hsparen{\ell,l,\varsigma,i}\in\mathbb J\times\mathbb L}$,
 $\mathbf H\curvearrowleft H_0\hsparen{s,y,\cdot}$,
 $\hsparen{Z_{\ell,\varsigma,i}}_{\hsparen{\ell,\varsigma,i}\in\mathbb I}\curvearrowleft\allowbreak
 \hsparen{X_{k+1,i,\ell,\varsigma}^\vartheta\hsparen{s,y}}_{\hsparen{\ell,\varsigma,i}\in\mathbb I}$,
 $Y\curvearrowleft\mathfrak B_{k+1}^\vartheta\hsparen{s,y}\mathbin{\tupleconcat}\allowbreak\mathfrak D_{k+1}^\vartheta\hsparen{s,y}$,
 $\hsparen{P_{\ell,i},Q_{\ell,i}}_{\ell\in\N_0,\,i\in\mathbb L}\curvearrowleft\allowbreak
 \hsparen{P_{k+1,i,\ell,0}^\vartheta\hsparen{s,y},\allowbreak P_{k+1,i,\ell,1}^\vartheta\hsparen{s,y}}_{\ell\in\N_0,\,i\in\mathbb L}$,
 $\hsparen{\Delta_{\ell,i}}_{\ell\in\N_0,\,i\in\mathbb L}\curvearrowleft\allowbreak
 \hsparen[\big]{\sum_{\varsigma=0}^{\min\hsset{1,\ell}}\hsparen{-1}^{\varsigma}
 P_{k+1,i,\ell-\varsigma,\varsigma}^\vartheta\hsparen{s,y}}_{\ell\in\N_0,\,i\in\mathbb L}$,
 $\mathcal M\curvearrowleft\sum_{\hsparen{i,\ell,\varsigma}\in I_{k+1}^\vartheta}2^\ell$,
 $\hsparen{\mathcal A_i}_{i\in\mathbb L}\curvearrowleft\allowbreak
 \hsparen[\big]{\sigma\hsparen{\mathcal F^{\vartheta\mathbin{\tupleconcat}\hsparen{3,i}}\cup\allowbreak
 \sigma\hsparen{Y_k^{\vartheta\mathbin{\tupleconcat}\hsparen{4,i,\ell,\varsigma,l}}\hsparen{s,y,\hsparen{1,0}}
 \colon\hsparen{\ell,l,\varsigma}\in\mathbb J}}}_{i\in\mathbb L}$
 in the notation of \cref{lem:sample:modulus});
}{that for all $\vartheta\in\Theta$, $s\in\hsopenclosed{0,T}$, $y\in\R^d$ it holds that
$\E\hsbrackets{\hsparen{\mathfrak B_{k+1}^\vartheta\hsparen{s,y},\mathfrak D_{k+1}^\vartheta\hsparen{s,y}}}
=H_0\hsparen{s,y,\mathbf z_k\hsparen{s,y}}$ and
\begin{equation}\llabel{coefficient-mean}
 \LpNorm{\hsparen{\mathfrak B_{k+1}^\vartheta\hsparen{s,y},\mathfrak D_{k+1}^\vartheta\hsparen{s,y}}}_{L^{2-\alpha_1\hsparen{k+1}/n}\hsparen{\Prob;\R^{2d+1}}}\le2B\dott
\end{equation}}
\argument{
 \lref{seed-law}; \lref{random-level}; \lref{disjoint-addresses}; \lref{indices}; \lref{tree}; \lref{tree-measurability}; \lref{tree-law}; \lref{calls}; \lref{hypothesis};
 Tonelli's theorem;
}{that for all $\vartheta\in\Theta$ it holds that
\begin{equation}\llabel{successor-count}
 \begin{split}
 \E\hsbrackets{W_{k+1}^\vartheta}
 &=1+\hsparen[\Bigg]{1+\E\hsbrackets[\Bigg]{\sum_{\hsparen{i,\ell,\varsigma}\in I_{k+1}^\vartheta}2^\ell}}\E\hsbrackets{W_k^\vartheta}\\
 &\le1+\hsparen{1+\alpha_7 n^{\alpha_2}}\hsbrackets{\hsparen{3+\alpha_7}n^{\alpha_2}}^k
 \le\hsbrackets{\hsparen{3+\alpha_7}n^{\alpha_2}}^{k+1}\dott
 \end{split}
\end{equation}}
\argument{
 \lref{accuracy-exponent}; \lref{depth}; \lref{seed-law}; \lref{smooth-data}; \lref{pair}; \lref{flux};
 \lref{pairs}; \lref{observers}; \lref{random-level}; \lref{disjoint-addresses};
 \lref{indices}; \lref{inputs}; \lref{level}; \lref{sample}; \lref{source}; \lref{tree-measurability};
 \lref{hypothesis}; \lref{coefficient-mean};
 Fubini's theorem; Jensen's inequality; Minkowski's inequality;
}{that for all $\vartheta\in\Theta$, $s\in\hsopenclosed{0,T}$, $y\in\R^d$, $E\in\mathcal B\hsparen{\R^{d+1}}$ it holds that
$\E\hsbrackets{\mathfrak{Z}_{k+1}^\vartheta\hsparen{s,y}}=\sqrt s\,\Xi_k\hsparen{s,y}$,
$\hsparen{\mathfrak{Z}_{k+1}^\vartheta}^{-1}\hsparen{E}\in
\mathcal B\hsparen{\hsopenclosed{0,T}\times\R^d}\otimes
\sigma\hsparen{\bigcup_{i=1}^4\mathcal F^{\vartheta\mathbin{\tupleconcat}\hsparen{i}}}$, and
\begin{equation}\llabel{source-moment}
 \LpNorm{\mathfrak{Z}_{k+1}^\vartheta\hsparen{s,y}}_{L^{2-\alpha_1\hsparen{k+1}/n}\hsparen{\Prob;\R^{d+1}}}
 \le 2B\hsparen{\sqrt s+\alpha_5\mathrm e^{\alpha_4 s}}\dott
\end{equation}}
\argument{
 \cref{def:analytic:heat-h.kernel}; \lref{seed-law}; \lref{pair}; \lref{pairs}; \lref{observers}; \lref{observer-bounds};
 \lref{arcsine}; \lref{sampling-laws}; \lref{time-law}; \lref{disjoint-addresses}; \lref{state};
 \lref{source-moment};
 the fact that for all $t\in\hsparen{0,\infty}$, $x,e\in\R^d$, $\vartheta\in\Theta$ and all bounded measurable
 $\mathfrak g\colon\R^d\to\R^{d+1}$ it holds that
 $\E\hsbrackets{\hsinner{e,\xi_d^\vartheta}\mathfrak g\hsparen{x+\sqrt{2t}\xi_d^\vartheta}}=
 \sqrt{2t}\hsparen{\mathbb{D}_e\heatP_t\mathfrak g}\hsparen{x}$;
 Fubini's theorem; the dominated convergence theorem;
}{that for all $\vartheta\in\Theta$, $t\in\hsopenclosed{0,T}$, $x\in\R^d$, $w=\hsparen{w_1,w_2}\in\R\times\R^d$ it holds that
\begin{equation}\llabel{successor-means}
 \begin{split}
 \E\hsbrackets{Y_{k+1}^\vartheta\hsparen{t,x,w}}
 &=w_1\hsbrackets[\bigg]{\hsparen{\heatP_t\hsparen{\Psi,\grad{\Psi}}}\hsparen{x}
 +\int_0^t\hsparen{\heatP_{t-s}\Xi_k\hsparen{s,\cdot}}\hsparen{x}\dd s}\\
 &\quad+\sqrt t\,\hsbrackets[\bigg]{\hsparen{\mathbb{D}_{w_2}\heatP_t\hsparen{\Psi,\grad{\Psi}}}\hsparen{x}
 +\int_0^t\hsparen{\mathbb{D}_{w_2}\heatP_{t-s}\Xi_k\hsparen{s,\cdot}}\hsparen{x}\dd s}\\
 &=w_1\mathbf z_{k+1}\hsparen{t,x}
 +\sqrt t\,\hsparen{\mathbb{D}_{w_2}\hsbrackets{\mathbf z_{k+1}\hsparen{t,\cdot}}}\hsparen{x}\dott
 \end{split}
\end{equation}}
\argument{
 \lref{moment-constants}; \lref{accuracy-exponent}; \lref{seed-law}; \lref{pairs}; \lref{observer-bounds};
 \lref{arcsine}; \lref{sampling-laws}; \lref{time-law}; \lref{disjoint-addresses};
 \lref{state}; \lref{source-moment};
 the fact that for all $\vartheta\in\Theta$, $e\in\R^d$ it holds that
 $\E\hsbrackets{\hsinner{e,\xi_d^\vartheta}^2}=\hsabs{e}^2$;
 \cref{lem:rec:arcsine} (applied for every $\vartheta\in\Theta$, $t\in\hsopenclosed{0,T}$ with
 $\hsparen{\Omega,\mathcal F,\Prob}\curvearrowleft\hsparen{\Omega,\mathcal S,\Prob}$,
 $V\curvearrowleft\hsparen{\mathfrak a^\vartheta}^2$, $a\curvearrowleft\alpha_4 t$ in the notation of \cref{lem:rec:arcsine});
 Fubini's theorem; Jensen's inequality; Minkowski's inequality;
}{that for all $\vartheta\in\Theta$, $t\in\hsopenclosed{0,T}$, $x\in\R^d$, $w=\hsparen{w_1,w_2}\in\R\times\R^d$ it holds that
\begin{equation}\llabel{successor-moments}
 \begin{split}
 &\mathrm e^{-\alpha_4 t}
 \LpNorm{Y_{k+1}^\vartheta\hsparen{t,x,w}}_{L^{2-\alpha_1\hsparen{k+1}/n}\hsparen{\Prob;\R^{d+1}}}\\
 &\quad\le\hsparen{\hsabs{w_1}+\hsabs{w_2}}\hsbrackets[\Big]{G_0+2G_1+2\pi BT+
 2\pi B\alpha_5\sqrt t\,\hsparen{\E\hsbrackets{\mathrm e^{-2\alpha_4t\hsparen{\mathfrak b^\vartheta}^2}}}^{1/2}}\\
 &\quad\le\hsparen{\hsabs{w_1}+\hsabs{w_2}}
 \hsbrackets[\bigg]{\frac{\alpha_5}{2}+2\sqrt3\pi B\alpha_5\hsparen[\Big]{\frac{T}{\alpha_4}}^{1/4}}
 \le\hsparen{\hsabs{w_1}+\hsabs{w_2}}\alpha_5\dott
 \end{split}
\end{equation}}
\startnewargseq
\argument{
 \lref{base}; \lref{successor-count}; \lref{successor-means}; \lref{successor-moments};
 induction;
}{\lref{induction,induction-moments}\dott}

In the following for every $i\in\hsset{1,2,\ldots,h_\varepsilon}$ let
$E_i\subseteq\Omega$ satisfy $E_i=\hsset{\omega\in\Omega\colon\sum_{l=1}^{N_\varepsilon}W_n^{\hsparen{i,l}}\hsparen{\omega}>Q_\varepsilon}$
and let $\mathbf U_i\colon\R^d\times\Omega\to\R$ satisfy for all $x\in\R^d$ that
\begin{equation}\llabel{blocks}
 \mathbf U_i\hsparen{x}=\frac{\mathbf1_{\Omega\backslash E_i}}{N_\varepsilon}
 \sum_{l=1}^{N_\varepsilon}\coord{Y_n^{\hsparen{i,l}}\hsparen{T,x,\hsparen{1,0}}}{1}
\end{equation}
and let $U\colon\R^d\times\Omega\to\R$ satisfy for all $x\in\R^d$ that
\begin{equation}\llabel{output}
 U\hsparen{x}=\clip_{-\alpha_6,\alpha_6}\hsparen{\operatorname{median}\hsparen{\mathbf U_1\hsparen{x},\mathbf U_2\hsparen{x},\ldots,\mathbf U_{h_\varepsilon}\hsparen{x}}}\ifnocf.
\end{equation}
\cfload[.]
\startnewargseq
\argument{
 \lref{tree-measurability}; \lref{blocks}; \lref{output};
}{that for all $i\in\hsset{1,2,\ldots,h_\varepsilon}$, $\mathfrak E\in\mathcal B\hsparen{\R}$ it holds that
$E_i\in\mathcal S$ and
\begin{equation}\llabel{output-measurability}
 \hsparen{\mathbf U_i}^{-1}\hsparen{\mathfrak E},U^{-1}\hsparen{\mathfrak E}
 \in\mathcal B\hsparen{\R^d}\otimes\mathcal S\dott
\end{equation}}
\argument{
 \lref{moment-constants}; \lref{accuracy-exponent}; \lref{budgets}; \lref{seed-law}; \lref{picard}; \lref{disjoint-addresses};
 \lref{tree-measurability}; \lref{tree-law}; \lref{induction}; \lref{induction-moments}; \lref{blocks}; \lref{output-measurability};
 \cref{lem:sample:mean} (applied for every $i\in\hsset{1,2,\ldots,h_\varepsilon}$, $x\in\R^d$ with
 $\hsparen{\Omega,\mathcal S,\Prob}\curvearrowleft\hsparen{\Omega,\mathcal S,\Prob}$,
 $p\curvearrowleft2-\alpha_1$, $m\curvearrowleft N_\varepsilon$, $\mathcal E\curvearrowleft\R$,
 $\hsinner{\cdot,\cdot}_{\mathcal E}\curvearrowleft\hsparen{\R^2\ni\hsparen{s_1,s_2}\mapsto s_1s_2\in\R}$,
 $\hsnorm{\cdot}_{\mathcal E}\curvearrowleft\hsabs{\cdot}$,
 $\hsparen{\mathcal Z_l}_{l=1}^{m}\curvearrowleft
 \hsparen{\coord{Y_n^{\hsparen{i,l}}\hsparen{T,x,\hsparen{1,0}}}{1}}_{l=1}^{N_\varepsilon}$
 in the notation of \cref{lem:sample:mean});
 Markov's inequality;
}{that for all $i\in\hsset{1,2,\ldots,h_\varepsilon}$, $x\in\R^d$ it holds that
$\hsabs{\mathbf w_n\hsparen{T,x}}\le \alpha_6$,
\begin{equation}\llabel{mean-error}
 \LpNorm[\bigg]{\frac1{N_\varepsilon}\sum_{l=1}^{N_\varepsilon}\coord{Y_n^{\hsparen{i,l}}\hsparen{T,x,\hsparen{1,0}}}{1}
 -\mathbf w_n\hsparen{T,x}}_{L^{2-\alpha_1}\hsparen{\Prob;\R}}
 \le2\alpha_6\hsparen{N_\varepsilon}^{-1/\alpha_2}\le\frac{\varepsilon}{256},
\end{equation}
\begin{equation}\llabel{failure}
 \text{and}\qquad
 \Prob\hsparen[\Big]{\hsabs{\mathbf U_i\hsparen{x}-\mathbf w_n\hsparen{T,x}}>\frac{\varepsilon}{8}}
 \le\Prob\hsparen{E_i}+32^{\alpha_1-2}
 \le\frac{N_\varepsilon\hsbrackets{\hsparen{3+\alpha_7}n^{\alpha_2}}^n}{Q_\varepsilon}+\frac1{32}\le\frac1{16}\dott
\end{equation}}
\argument{
 \lref{budgets}; \lref{seed-law}; \lref{bias}; \lref{disjoint-addresses}; \lref{tree-measurability}; \lref{tree-law}; \lref{blocks}; \lref{output}; \lref{output-measurability}; \lref{mean-error}; \lref{failure};
 the fact that for all $x\in\R^d$ it holds that
 $\hsset{\omega\in\Omega\colon\hsabs{U\hsparen{x,\omega}-\mathbf w_n\hsparen{T,x}}>\varepsilon/8}\subseteq
 \hsset{\omega\in\Omega\colon\sum_{i=1}^{h_\varepsilon}\mathbf1_{\hsparen{\varepsilon/8,\infty}}\hsparen{\hsabs{\mathbf U_i\hsparen{x,\omega}-\mathbf w_n\hsparen{T,x}}}
 \ge\hsparen{h_\varepsilon+1}/2}$;
 the triangle inequality;
}{that for all $x\in\R^d$ it holds that
$\Prob\hsparen{\hsabs{U\hsparen{x}-\mathbf w_n\hsparen{T,x}}>\varepsilon/8}
\le2^{h_\varepsilon}16^{-\hsparen{h_\varepsilon+1}/2}=2^{-h_\varepsilon-2}$ and
\begin{equation}\llabel{eq:spacetime:error}
 \LpNorm{U\hsparen{x}-u_d\hsparen{T,x}}_{L^2\hsparen{\Prob;\R}}
 \le\frac{\varepsilon}{4}+\hsparen[\Big]{\frac{\varepsilon^2}{64}+\hsparen{\alpha_6}^2\,2^{-h_\varepsilon}}^{1/2}
 \le\frac{\hsparen{2+\sqrt2}\varepsilon}{8}\le\varepsilon\dott
\end{equation}}
In the following let
$\mathcal L_j^\vartheta\colon\Omega\to\hsset{\varnothing}\cup\bigcup_{m=1}^\infty\hsparen{\N^2\times\hsset{0,1}}^m$,
$\hsparen{j,\vartheta}\in\hsset{0,1,\ldots,n}\times\Theta$, satisfy for all
$j\in\hsset{1,2,\ldots,n}$, $\vartheta\in\Theta$ that $\mathcal L_0^\vartheta=\varnothing$ and
\begin{equation}\llabel{decisions}
 \begin{split}
 \mathcal L_j^\vartheta={}&
 \hsparen[\bigg]{\mathop{\tupleconcat}\nolimits_{i=1}^{R_j}
 \mathop{\tupleconcat}\nolimits_{l=1}^{J_i^\vartheta+1}
 \hsparen[\big]{\hsparen{\gamma\hsparen{\vartheta\mathbin{\tupleconcat}\hsparen{1,i},1},l,\mathbf1_{\hsopenclosed{0,q^l}}\hsparen{\zeta^{\vartheta\mathbin{\tupleconcat}\hsparen{1,i}}}}}}
 \mathbin{\tupleconcat}\mathcal L_{j-1}^{\vartheta\mathbin{\tupleconcat}\hsparen{2}}\\
 &\mathbin{\tupleconcat}
 \mathop{\tupleconcat}\nolimits_{i=1}^{R_j}
 \mathop{\tupleconcat}\nolimits_{\varsigma=1}^{1+\min\hsset{1,J_i^\vartheta}}
 \mathop{\tupleconcat}\nolimits_{l=1}^{2^{J_i^\vartheta+1-\varsigma}}
 \mathcal L_{j-1}^{\vartheta\mathbin{\tupleconcat}\hsparen{4,i,J_i^\vartheta+1-\varsigma,\varsigma-1,l}}
 \end{split}
\end{equation}
and for every $i\in\hsset{1,2,\ldots,h_\varepsilon}$ let
$\mathscr P_i=\hsset{\mathop{\tupleconcat}\nolimits_{l=1}^{N_\varepsilon}
 \mathcal L_n^{\hsparen{i,l}}\hsparen{\omega}\colon\omega\in\Omega\backslash E_i}$ \cfload.
\startnewargseq
\argument{
 \lref{initial-state}; \lref{indices}; \lref{tree}; \lref{decisions};
 the fact that for all $k\in\N_0$ it holds that $k+1\le2^k$;
}{that for all $j\in\hsset{1,2,\ldots,n}$, $\vartheta\in\Theta$, $\omega\in\Omega$ it holds that
\begin{equation}\llabel{length}
 \mathcal L_j^\vartheta\hsparen{\omega}\in
 \bigcup_{l=1}^{W_j^\vartheta\hsparen{\omega}-1}\hsparen{\N^2\times\hsset{0,1}}^l\dott
\end{equation}}
\argument{
 \lref{random-level}; \lref{blocks}; \lref{decisions}; \lref{length};
 the fact that for all $\vartheta\in\Theta$, $i,l\in\N$ it holds that
 $\mathbf1_{\hsopenclosed{0,q^l}}\hsparen{\zeta^{\vartheta\mathbin{\tupleconcat}\hsparen{1,i}}}
 =\mathbf1_{\hsclosedopen{l,\infty}}\hsparen{J_i^\vartheta}$;
}{that for all $i\in\hsset{1,2,\ldots,h_\varepsilon}$, $m,k\in\N$, $j\in\hsset{1,2,\ldots,m}$,
$y=\hsparen{y_1,y_2,\ldots,y_m}$, $z=\hsparen{z_1,z_2,\ldots,z_k}\in\mathscr P_i$
with $m\le k$ and $\forall\,l\in\N\cap\hsclosedopen{1,j}\colon\coord{y_l}{3}=\coord{z_l}{3}$
it holds that $m\le Q_\varepsilon$,
$\hsparen{\coord{y_j}{1},\coord{y_j}{2}}=\hsparen{\coord{z_j}{1},\coord{z_j}{2}}$, and
\begin{equation}\llabel{prefix}
 \hsparen{j<m}\lor\hsparen{m=k}\lor\hsparen{\coord{y_j}{3}\ne\coord{z_j}{3}}\dott
\end{equation}}
\startnewargseq
\argument{
 \lref{oracles}; \lref{random-level}; \lref{initial-state}; \lref{indices}; \lref{tree};
 \lref{blocks}; \lref{decisions}; \lref{prefix};
}{that for all $i\in\hsset{1,2,\ldots,h_\varepsilon}$ it holds that $\#\mathscr P_i\le2^{Q_\varepsilon}$ and
\begin{equation}\llabel{successful-paths}
 \Omega\backslash E_i
 =\bigcup_{m=1}^{Q_\varepsilon}\bigcup_{y\in\mathscr P_i\cap\hsparen{\N^2\times\hsset{0,1}}^m}
 \bigcap_{j=1}^m
 \hsset{\omega\in\Omega\colon\mathbf1_{\hsopenclosed{0,q^{\coord{y_j}{2}}}}\hsparen{\phi_{\hsparen{d,2}}\hsparen{\omega,\coord{y_j}{1}}}=\coord{y_j}{3}}\dott
\end{equation}}
In the following let $L=10^3\hsparen{d+1}^2$, $D=\hsbrackets{0,\sqrt T}\times\R^{2d+1}$,
for every $u,v,h\in\N$, $k\in\N_0$, $A\in\mathcal P\hsparen{\R^u}\backslash\hsset{\varnothing}$,
$E\in\mathcal P\hsparen{\Omega}\backslash\hsset{\varnothing}$ let
$\mathscr C_{u,v}\hsparen{A,E,h,k}\subseteq\hsparen{\R^v}^{A\times\Omega}$ satisfy
\begin{equation}\llabel{bounded-runs}
\begin{aligned}
 &\mathscr C_{u,v}\hsparen{A,E,h,k}\\
 &\quad=\bigcup_{m=u}^\infty\bigcup_{\substack{\mathcal V\in\programspace\hsparen{\Omega,\mathcal D_d,v}\\\coord{\mathcal V}{3}=m}}
 \bigcap_{x\in A,\,\omega\in\Omega}
 \bigcup_{\substack{\hsparen{\ell,\mathsf p,V,\mu,\mathsf t}\in\registerrun\hsparen{\mathcal V,
 x\mathbin{\tupleconcat}\mathop{\tupleconcat}\nolimits_{i=1}^{m-u}\hsparen{0},\omega}\\
 \work\hsparen{\mathop{\tupleconcat}\nolimits_{i=1}^\ell\hsparen{\mu\hsparen{i-1}}}\le h,\,
 \mathsf t^{-1}\hsparen{\hsset{\hsparen{1,2}}}=\varnothing,\,\#\mathsf t^{-1}\hsparen{\hsset{\hsparen{1,4}}}\le k}}\\
 &\qquad\hsset[\big]{g\in\hsparen{\R^v}^{A\times\Omega}\colon
 \hsbrackets[\big]{\hsparen{\omega\notin E}\lor
 \hsparen{\operatorname{sel}_{m,v}\hsparen{V\hsparen{\ell},\coord{\mathcal V}{6}}=g\hsparen{x,\omega}}}},
\end{aligned}
\end{equation}
for every $\vartheta\in\Theta$ let $\mathbf{X}^\vartheta\colon\hsbrackets{0,\sqrt T}\times\R^d\times\Omega\to\R^{d+2}$
satisfy for all $r\in\hsbrackets{0,\sqrt T}$, $x\in\R^d$ that
\begin{equation}\llabel{time-registers}
 \mathbf{X}^\vartheta\hsparen{r,x}
 =\hsparen{r\mathfrak a^\vartheta,\hsparen{r\mathfrak a^\vartheta}^2,
 x+\sqrt2\,r\mathfrak b^\vartheta\xi_d^{\vartheta\mathbin{\tupleconcat}\hsparen{0,1}}},
\end{equation}
for every $j\in\hsset{0,1,\ldots,n}$, $\vartheta\in\Theta$ let
$\mathbf Y_j^\vartheta\colon D\times\Omega\to\R^{d+1}$ satisfy for all
$r\in\hsopenclosed{0,\sqrt T}$, $x\in\R^d$, $z\in\R^{d+1}$ that
\begin{equation}\llabel{time-state}
 \mathbf Y_j^\vartheta\hsparen{0,x,z}=0
 \qquad\text{and}\qquad
 \mathbf Y_j^\vartheta\hsparen{r,x,z}=Y_j^\vartheta\hsparen{r^2,x,z},
\end{equation}
and for every $j\in\hsset{0,1,\ldots,n}$, $\vartheta\in\Theta$, $\omega\in\Omega$ let
$\mathscr Z_j^\vartheta\hsparen{\omega}=\hsset{\varpi\in\Omega\colon\mathcal L_j^\vartheta\hsparen{\varpi}=\mathcal L_j^\vartheta\hsparen{\omega}}$
\cfload.
\startnewargseq
\argument{
 \cref{def:cost:register.register-arithmetic}; \cref{def:cost:register.register-instructions};
 \cref{def:cost:register.register-transition}; \cref{def:cost:register.register-input-runs};
 \cref{set:cost:work.work-trace};
 \lref{oracles}; \lref{regularization}; \lref{coefficient}; \lref{smooth-data}; \lref{pairs}; \lref{observers}; \lref{bounded-runs};
 the assumption that for all $i\in\hsset{1,3,4}$, $\omega\in\Omega$, $y\in D_{\hsparen{d,i}}$ it holds that
 $\varphi_{\hsparen{d,i}}\hsparen{\omega,y}=1$;
 the fact that for all $\vartheta\in\Theta$, $m\in\N$, $k\in\hsset{1,2,\ldots,m}$ it holds that
 $\xi_{m,k}^\vartheta=\phi_{\hsparen{d,1}}\hsparen{\cdot,\gamma\hsparen{\vartheta,k}}$;
 the fact that for all $z\in\R^{d+1}$ it holds that
 $\mathfrak C\hsparen{z}=z\min\hsset{1,2\rho^2\hsparen{\rho^2+\hsabs{z}^2}^{-1}}$;
 the fact that for all $m\in\hsset{d,2d+1}$ it holds that
 $m+3m+2\hsparen{2d+15}+m+3+\hsparen{m+1}\le16m+64$
 and $\hsparen{2m+4}\hsparen{16m+64}+m+1+8\hsparen{d+1}\le L$;
}{that for all $\vartheta\in\Theta$ it holds that
\begin{equation}\llabel{local-observer-work}
 \mathcal A_d^\vartheta\hsparen{g_d,\cdot,\cdot}\in\mathscr C_{d,d+1}\hsparen{\R^d,\Omega,L,0}
 \qquad\text{and}\qquad
 \mathcal H^\vartheta\in\mathscr C_{2d+2,2d+1}\hsparen{D_{\hsparen{d,4}},\Omega,L,8d+12}\dott
\end{equation}}
\argument{
 \cref{def:cost:register.register-arithmetic}; \cref{def:cost:register.register-instructions};
 \cref{def:cost:register.register-transition}; \cref{def:cost:register.register-input-runs};
 \cref{set:cost:work.work-trace};
 \lref{oracles}; \lref{arcsine}; \lref{bounded-runs}; \lref{time-registers};
 the assumption that for all $\omega\in\Omega$, $m\in\N$ it holds that $\varphi_{\hsparen{d,1}}\hsparen{\omega,m}=1$;
 the fact that for all $\vartheta\in\Theta$, $m\in\hsset{2,d}$, $k\in\hsset{1,2,\ldots,m}$ it holds that
 $\xi_{m,k}^\vartheta=\phi_{\hsparen{d,1}}\hsparen{\cdot,\gamma\hsparen{\vartheta,k}}$;
 the fact that $d+2+20+4+2d\le L$;
}{that for all $\vartheta\in\Theta$, $r\in\hsopenclosed{0,\sqrt T}$, $x\in\R^d$ it holds that
$\mathbf{X}^\vartheta\in\mathscr C_{d+1,d+2}\hsparen{\hsbrackets{0,\sqrt T}\times\R^d,\Omega,L,0}$ and
\begin{equation}\llabel{child-time}
 \mathbf{X}^\vartheta\hsparen{r,x}
 =\hsparen{\sqrt{r^2\hsparen{\mathfrak a^\vartheta}^2},r^2\hsparen{\mathfrak a^\vartheta}^2,
 x+\sqrt{2r^2}\,\mathfrak b^\vartheta\xi_d^{\vartheta\mathbin{\tupleconcat}\hsparen{0,1}}}\dott
\end{equation}}
In the following for every $j\in\hsset{1,2,\ldots,n}$, $\vartheta\in\Theta$, $\omega\in\Omega$ let
$\mathscr I_j^\vartheta\hsparen{\omega}\subseteq\Theta$ satisfy
\begin{equation}\llabel{child-addresses}
 \mathscr I_j^\vartheta\hsparen{\omega}
 =\hsset{\vartheta\mathbin{\tupleconcat}\hsparen{2}}\cup
 \bigcup_{\hsparen{i,\ell,\varsigma}\in I_j^\vartheta\hsparen{\omega}}\bigcup_{l=1}^{2^\ell}\hsset{\vartheta\mathbin{\tupleconcat}\hsparen{4,i,\ell,\varsigma,l}}\ifnocf.
\end{equation}
\cfload[.]
\startnewargseq
\argument{
 \lref{random-level}; \lref{indices}; \lref{tree}; \lref{decisions}; \lref{child-addresses};
 the fact that $\gamma$ is injective;
}{that for all $j\in\hsset{1,2,\ldots,n}$, $\vartheta\in\Theta$, $\omega\in\Omega$,
$\varpi\in\mathscr Z_j^\vartheta\hsparen{\omega}$ it holds that
$I_j^\vartheta\hsparen{\varpi}=I_j^\vartheta\hsparen{\omega}$,
$\mathscr Z_j^\vartheta\hsparen{\omega}\subseteq
 \bigcap_{\upsilon\in\mathscr I_j^\vartheta\hsparen{\omega}}\mathscr Z_{j-1}^\upsilon\hsparen{\omega}$, 
\begin{equation}\llabel{child-totals}
 \#\mathscr I_j^\vartheta\hsparen{\omega}
 =1+{\textstyle\sum_{\hsparen{i,\ell,\varsigma}\in I_j^\vartheta\hsparen{\omega}}}2^\ell,
 \qquad\text{and}\qquad
 W_j^\vartheta\hsparen{\omega}=1+{\textstyle\sum_{\upsilon\in\mathscr I_j^\vartheta\hsparen{\omega}}}W_{j-1}^\upsilon\hsparen{\omega}\dott
\end{equation}}
We claim that for all $j\in\hsset{0,1,\ldots,n}$, $\vartheta\in\Theta$, $\omega\in\Omega$ it holds that
\begin{equation}\llabel{node-work}
 \mathbf Y_j^\vartheta\in\mathscr C_{2d+2,d+1}\hsparen[\big]{D,\mathscr Z_j^\vartheta\hsparen{\omega},
 \hsparen{6W_j^\vartheta\hsparen{\omega}-2}L,\hsparen{8d+12}\hsparen{W_j^\vartheta\hsparen{\omega}-1}}.
\end{equation}
We now prove \lref{node-work} by induction on $j\in\hsset{0,1,\ldots,n}$.
For the base case $j=0$:
\startnewargseq
\argument{
 \cref{def:cost:register.register-transition}; \cref{def:cost:register.register-input-runs};
 \lref{initial-state}; \lref{bounded-runs}; \lref{time-state};
}{that for all $\vartheta\in\Theta$, $\omega\in\Omega$ it holds that
\begin{equation}\llabel{node-work-base}
 \mathbf Y_0^\vartheta\in\mathscr C_{2d+2,d+1}\hsparen{D,\mathscr Z_0^\vartheta\hsparen{\omega},4L,0}\dott
\end{equation}}
This proves \lref{node-work} in the base case $j=0$.
For the induction step we assume that there exists $k\in\hsset{0,1,\ldots,n-1}$ which satisfies for all
$\vartheta\in\Theta$, $\omega\in\Omega$ that
\begin{equation}\llabel{node-work-hypothesis}
 \mathbf Y_k^\vartheta\in\mathscr C_{2d+2,d+1}\hsparen[\big]{D,\mathscr Z_k^\vartheta\hsparen{\omega},
 \hsparen{6W_k^\vartheta\hsparen{\omega}-2}L,\hsparen{8d+12}\hsparen{W_k^\vartheta\hsparen{\omega}-1}}.
\end{equation}
\startnewargseq
\argument{
 \lref{child-totals};
}{that for all $\vartheta\in\Theta$, $\omega\in\Omega$, $b\in\N_0$
with $b+1=\#\mathscr I_{k+1}^\vartheta\hsparen{\omega}$ it holds that
\begin{equation}\llabel{node-allowance}
 \hsparen{4+2b}L+
 {\textstyle\sum_{\upsilon\in\mathscr I_{k+1}^\vartheta\hsparen{\omega}}}
 \hsparen{6W_k^\upsilon\hsparen{\omega}-2}L
 =\hsparen{6W_{k+1}^\vartheta\hsparen{\omega}-4}L
\end{equation}
\begin{equation}\llabel{node-observations}
 \text{and}\qquad
 b+{\textstyle\sum_{\upsilon\in\mathscr I_{k+1}^\vartheta\hsparen{\omega}}}
 \hsparen{W_k^\upsilon\hsparen{\omega}-1}
 = W_{k+1}^\vartheta\hsparen{\omega}-2\dott
\end{equation}}
\argument{
 \cref{def:cost:register.register-selection}; \cref{def:cost:register.register-replacement};
 \cref{def:cost:register.register-arithmetic}; \cref{def:cost:register.register-instructions};
 \cref{def:cost:register.register-transition}; \cref{def:cost:register.register-programs};
 \cref{def:cost:register.register-runs}; \cref{def:cost:register.register-input-runs};
 \cref{set:cost:work.work-trace}; \cref{set:cost:work.work-sequence};
 \lref{oracles}; \lref{inputs}; \lref{level}; \lref{sample}; \lref{source}; \lref{state};
 \lref{bounded-runs}; \lref{time-state}; \lref{local-observer-work}; \lref{child-time};
 \lref{child-addresses}; \lref{child-totals}; \lref{node-work-hypothesis};
 \lref{node-allowance}; \lref{node-observations};
 the assumption that for all $\varpi\in\Omega$, $m\in\N$ it holds that $\varphi_{\hsparen{d,1}}\hsparen{\varpi,m}=1$;
 the fact that for all $\vartheta\in\Theta$, $l\in\hsset{1,2,\ldots,d}$ it holds that
 $\xi_{d,l}^\vartheta=\phi_{\hsparen{d,1}}\hsparen{\cdot,\gamma\hsparen{\vartheta,l}}$;
 the fact that $1+d+32\hsparen{d+1}\le L$;
 the fact that for all $m\in\N$ it holds that $m\hsparen{d+1}+\hsparen{m+2}\hsparen{2d+1}\le mL$;
}{that for all $\vartheta\in\Theta$, $\omega\in\Omega$ it holds that
\begin{equation}\llabel{node-work-step}
 \mathbf Y_{k+1}^\vartheta\in\mathscr C_{2d+2,d+1}\hsparen[\big]{D,\mathscr Z_{k+1}^\vartheta\hsparen{\omega},
 \hsparen{6W_{k+1}^\vartheta\hsparen{\omega}-2}L,\hsparen{8d+12}\hsparen{W_{k+1}^\vartheta\hsparen{\omega}-1}}\dott
\end{equation}}
\argument{\lref{node-work-base}; \lref{node-work-step}; induction;}{\lref{node-work}\dott}
In the following for every $i\in\hsset{1,2,\ldots,h_\varepsilon}$, $y\in\mathscr P_i$ let
$\mathscr E_i\hsparen{y}\subseteq\Omega$ satisfy
\begin{equation}\llabel{path-event}
 \mathscr E_i\hsparen{y}=
 \hsset{\omega\in\Omega\backslash E_i\colon
 \mathop{\tupleconcat}\nolimits_{l=1}^{N_\varepsilon}\mathcal L_n^{\hsparen{i,l}}\hsparen{\omega}=y}\ifnocf.
\end{equation}
\cfload[.]
\startnewargseq
\argument{
 \lref{decisions}; \lref{prefix}; \lref{successful-paths}; \lref{path-event};
 the fact that $\gamma$ is injective;
 the fact that for all $\vartheta\in\Theta$ it holds that
 $\zeta^\vartheta=\phi_{\hsparen{d,2}}\hsparen{\cdot,\gamma\hsparen{\vartheta,1}}$;
}{that for all $i\in\hsset{1,2,\ldots,h_\varepsilon}$, $m\in\N$,
$y=\hsparen{y_1,y_2,\ldots,y_m}\in\mathscr P_i$, $\omega\in\mathscr E_i\hsparen{y}$ it holds that
\begin{equation}\llabel{path-inputs}
 \bigcap_{j=1}^m\hsset{\varpi\in\Omega\colon
 \mathbf1_{\hsopenclosed{0,q^{\coord{y_j}{2}}}}\hsparen{\phi_{\hsparen{d,2}}\hsparen{\varpi,\coord{y_j}{1}}}=\coord{y_j}{3}}
 =\mathscr E_i\hsparen{y}
 \subseteq\bigcap_{l=1}^{N_\varepsilon}\mathscr Z_n^{\hsparen{i,l}}\hsparen{\omega}\dott
\end{equation}}
\argument{
 \cref{def:cost:register.register-instructions}; \cref{def:cost:register.register-transition};
 \cref{def:cost:register.register-input-runs}; \cref{set:cost:work.work-sequence};
 \lref{blocks}; \lref{bounded-runs}; \lref{time-state}; \lref{node-work}; \lref{path-event}; \lref{path-inputs};
 the fact that for all $i\in\hsset{1,2,\ldots,h_\varepsilon}$, $y\in\mathscr P_i$ it holds that
 $\mathscr E_i\hsparen{y}\ne\varnothing$;
 the fact that for all $x\in\R^d$, $\vartheta\in\Theta$ it holds that
 $\mathbf Y_n^\vartheta\hsparen{\sqrt T,x,\hsparen{1,0}}=Y_n^\vartheta\hsparen{T,x,\hsparen{1,0}}$;
}{that for all $i\in\hsset{1,2,\ldots,h_\varepsilon}$, $y\in\mathscr P_i$ it holds that
\begin{equation}\llabel{path-evaluation}
 \hsparen{\R^d\times\Omega\ni\hsparen{x,\omega}\mapsto\hsparen{\mathbf U_i\hsparen{x,\omega}}\in\R^1}
 \in\mathscr C_{d,1}\hsparen{\R^d,\mathscr E_i\hsparen{y},6LQ_\varepsilon+N_\varepsilon,\hsparen{8d+12}Q_\varepsilon}\dott
\end{equation}}
In the following for every $p,l,s,b_0,b_1\in\N$ let
$\mathsf G_{p,l,s,b_0,b_1}\in\hsparen{\bigcup_{m=1}^\infty\coord{\registermodel\hsparen{\Omega,\mathcal D_d,d+4,m}}{1}}^5$ satisfy
\begin{equation}\llabel{path-test}
 \begin{aligned}
 &\mathsf G_{p,l,s,b_0,b_1}\\
 &\quad=\hsparen[\Bigg]{\begin{aligned}
 &\hsparen{0,d+2,p,s+1},\hsparen{0,d+3,q^l,s+2},\hsparen{7,2,\hsparen{d+2},\hsparen{d+4},s+3},\\
 &\hsparen{6,d+4,d+1,b_0,s+4},\hsparen{6,d+4,d+3,b_1,b_0}
 \end{aligned}}\ifnocf.
 \end{aligned}
\end{equation}
\cfload[.]
\startnewargseq
\argument{
 \cref{def:cost:register.register-selection}; \cref{def:cost:register.register-replacement};
 \cref{def:cost:register.register-instructions}; \cref{def:cost:register.register-transition};
 \cref{def:cost:register.register-programs}; \cref{def:cost:register.register-runs};
 \cref{def:cost:register.register-input-runs}; \cref{set:cost:work.work-trace}; \cref{set:cost:work.work-sequence};
 \lref{oracles}; \lref{budgets}; \lref{blocks}; \lref{prefix}; \lref{successful-paths};
 \lref{bounded-runs}; \lref{path-inputs}; \lref{path-evaluation}; \lref{path-test};
 the assumption that for all $\omega\in\Omega$, $p\in\N$ it holds that
 $\varphi_{\hsparen{d,2}}\hsparen{\omega,p}=1$;
 the fact that for all $z\in\hsbrackets{0,1}$, $l\in\N$ it holds that
 $\mathbf1_{\hsopenclosed{0,q^l}}\hsparen{z}=\mathbf1_{\hsparen{0,\infty}}\hsparen{z}
 \hsparen{1-\mathbf1_{\hsparen{0,\infty}}\hsparen{z-q^l}}$;
}{that for all $i\in\hsset{1,2,\ldots,h_\varepsilon}$ there exists
$\mathcal R_i\in\programspace\hsparen{\Omega,\mathcal D_d,1}$ with $\coord{\mathcal R_i}{3}\ge d$
which satisfies that for all $x\in\R^d$, $\omega\in\Omega$ there exists
$\hsparen{\ell,\mathsf p,V,\mu,\mathsf t}\in\registerrun\hsparen{\mathcal R_i,
 x\mathbin{\tupleconcat}\mathop{\tupleconcat}\nolimits_{j=1}^{\coord{\mathcal R_i}{3}-d}\hsparen{0},\omega}$ such that
$\operatorname{sel}_{\coord{\mathcal R_i}{3},1}\hsparen{V\hsparen{\ell},\coord{\mathcal R_i}{6}}
=\hsparen{\mathbf U_i\hsparen{x,\omega}}$,
$\sum_{j=0}^{\ell-1}\mathbf1_{\hsset{\hsparen{1,2}}}\hsparen{\mathsf t\hsparen{j}}\le Q_\varepsilon$,
$\sum_{j=0}^{\ell-1}\mathbf1_{\hsset{\hsparen{1,4}}}\hsparen{\mathsf t\hsparen{j}}
\le\hsparen{8d+12}Q_\varepsilon$, and
\begin{equation}\llabel{block-work}
 \work\hsparen{\mathop{\tupleconcat}\nolimits_{j=1}^{\ell}\hsparen{\mu\hsparen{j-1}}}
 \le 3Q_\varepsilon+N_\varepsilon+6LQ_\varepsilon
 \le 10^4\hsparen{d+1}^2Q_\varepsilon\dott
\end{equation}}
\startnewargseq
\argument{
 \cref{def:cost:register.register-instructions}; \cref{def:cost:register.register-transition};
 \cref{def:cost:register.register-programs}; \cref{def:cost:register.register-runs};
 \cref{def:cost:register.register-input-runs}; \cref{set:cost:work.work-trace};
 \lref{budgets}; \lref{output}; \lref{block-work};
}{that there exists $\mathcal T\in\programspace\hsparen{\Omega,\mathcal D_d,1}$ with $\coord{\mathcal T}{3}\ge d$
which satisfies that for all $x\in\R^d$, $\omega\in\Omega$ there exists
$\hsparen{\ell,\mathsf p,V,\mu,\mathsf t}\in\registerrun\hsparen{\mathcal T,
 x\mathbin{\tupleconcat}\mathop{\tupleconcat}\nolimits_{j=1}^{\coord{\mathcal T}{3}-d}\hsparen{0},\omega}$ such that
$\operatorname{sel}_{\coord{\mathcal T}{3},1}\hsparen{V\hsparen{\ell},\coord{\mathcal T}{6}}=\hsparen{U\hsparen{x,\omega}}$ and
\begin{equation}\llabel{eq:spacetime:work}
 \work\hsparen{\mathop{\tupleconcat}\nolimits_{j=1}^{\ell}\hsparen{\mu\hsparen{j-1}}}
 +d{\textstyle\sum_{j=0}^{\ell-1}\mathbf1_{\hsset{\hsparen{1,4}}}\hsparen{\mathsf t\hsparen{j}}}
 \le\hsparen{10^4+8}\hsparen{d+1}^2h_\varepsilon Q_\varepsilon+\frac{h_\varepsilon\hsparen{h_\varepsilon-1}}2+2\dott
\end{equation}}
\startnewargseq
\argument{
 \lref{oracles}; \lref{pairs}; \lref{observers}; \lref{random-level}; \lref{arcsine}; \lref{sampling-laws};
 \lref{initial-state}; \lref{indices}; \lref{tree}; \lref{inputs}; \lref{level}; \lref{sample}; \lref{source}; \lref{state};
 \lref{blocks}; \lref{output}; \lref{decisions}; \lref{successful-paths};
 the fact that $\sum_{i=1}^{h_\varepsilon}\#\mathscr P_i\le h_\varepsilon 2^{Q_\varepsilon}<\infty$;
}{that there exists $m\in\N$ which satisfies that for all
$x\in\R^d$, $\omega=\hsparen{\omega_1,\omega_2,\ldots}\in\Omega$ it holds that
\begin{equation}\llabel{finite-coordinates}
 U\hsparen{x,\omega}=U\hsparen{x,\hsparen{\omega_1,\omega_2,\ldots,\omega_m,\hsparen{0,0},\hsparen{0,0},\ldots}}\dott
\end{equation}}
In the following let $\Upsilon=\hsparen{\Upsilon_1,\Upsilon_2,\ldots}\colon\Omega\to\R^\N$
satisfy for all $j\in\N$ that
$\hsparen{\Upsilon_{2j-1},\Upsilon_{2j}}
=\hsparen{\phi_{\hsparen{d,1}}\hsparen{\cdot,j},\phi_{\hsparen{d,2}}\hsparen{\cdot,j}}$
and for every $l\in\N$ let $\mathbf f_l\colon\R^d\times\R^l\to\R$ satisfy
for all $x\in\R^d$, $y=\hsparen{y_1,\ldots,y_l}\in\R^l$ that
\begin{equation}\llabel{reconstruction}
 \mathbf f_l\hsparen{x,y}=\begin{cases}
 U\hsparen{x,\hsparen{\hsparen{y_1,\clip_{0,1}\hsparen{y_2}},\ldots,
 \hsparen{y_{2m-1},\clip_{0,1}\hsparen{y_{2m}}},\hsparen{0,0},\ldots}}&\colon l=2m\\
 0&\colon l\ne2m\ifnocf.
 \end{cases}
\end{equation}
\cfload[.]
\startnewargseq
\argument{
 \lref{oracles}; \lref{output-measurability}; \lref{finite-coordinates}; \lref{reconstruction};
 the countable product measure theorem;
}{that for all $j,l\in\N$, $x\in\R^d$ it holds that
$\Omega\ni\omega\mapsto2m\in\N_0$, $\R^d\ni y\mapsto0\in\R$, $\Upsilon$, and $\mathbf f_l$ are measurable,
that $\hsparen{\Upsilon_{2j-1}}_*\hsparen{\Prob}=\mathcal N\hsparen{0,1}$,
that $\hsparen{\Upsilon_{2j}}_*\hsparen{\Prob}=\operatorname{Unif}\hsparen{\hsbrackets{0,1}}$,
that $\hsset{\omega\in\Omega\colon 2m=0}=\varnothing$,
that $\hsset{\omega\in\Omega\colon 2m=l}\in\hsset{\varnothing,\Omega}$, and that
\begin{equation}\llabel{finite-output}
 U\hsparen{x}=\mathbf f_{2m}\hsparen{x,\hsparen{\Upsilon_1,\Upsilon_2,\ldots,\Upsilon_{2m}}}\dott
\end{equation}}
\argument{
 \lref{budgets}; \lref{scalar-budget}; \lref{output-measurability}; \lref{eq:spacetime:error};
 \lref{eq:spacetime:work}; \lref{reconstruction}; \lref{finite-output};
 the fact that $d\in\N$ and $\varepsilon\in\hsopenclosed{0,1}$ were arbitrary;
}{\cref{thm:spacetime.claim-approximation,thm:spacetime.claim-budget}\dott}
\startnewargseq
\argument{
 \cref{thm:spacetime.claim-approximation}; \cref{thm:spacetime.claim-budget};
}{\cref{thm:spacetime.approximation}\dott}
\end{aproof}

\begin{athm}{corollary}{cor:spacetime:time}
Assume \cref{set:cost:work}, let $T,\eta\in\hsparen{0,\infty}$, $\theta\in\hsclosedopen{0,1}$, $L_0,L_1,G_0,G_1\in\R$,
for every $R\in\R$ let $K_R\in\R$,
for every $d\in\N$ let $g_d\in C\hsparen{\R^d,\R}$,
$F_d=\hsparen{F_d\hsparen{t,z}}_{\hsparen{t,z}\in\hsbrackets{0,T}\times\R^{d+1}}
\in C\hsparen{\hsbrackets{0,T}\times\R^{d+1},\R}$
satisfy for all $t\in\hsbrackets{0,T}$ that
$F_d\hsparen{t,\cdot}\in C^1\hsparen{\R^{d+1},\R}$, $\supnorm{g_d}_\infty\le G_0$,
$\lipconstant\hsparen{g_d}\le G_1$, $\hsabs{F_d\hsparen{t,0}}\le L_0$, and
$\lipconstant\hsparen{F_d\hsparen{t,\cdot}}\le L_1$,
assume for all $d\in\N$, $R\in\hsclosedopen{1,\infty}$, $t\in\hsbrackets{0,T}$, $z,v\in\R^{d+1}$
with $\max\hsset{\hsabs{z},\hsabs{v}}\le R$ that
\begin{equation}\llabel{modulus}
 \hsabs{\hsparen{\grad[z]{F_d}}\hsparen{t,z}-\hsparen{\grad[z]{F_d}}\hsparen{t,v}}\le K_R\hsabs{z-v},
\end{equation}
for every $d\in\N$ let
$\mathbb F_d=\hsparen{\mathbb F_d\hsparen{t,x,z}}_{\hsparen{t,x,z}\in\hsbrackets{0,T}\times\R^d\times\R^{d+1}}
\colon\hsbrackets{0,T}\times\R^d\times\R^{d+1}\to\R$ satisfy for all
$t\in\hsbrackets{0,T}$, $x\in\R^d$, $z\in\R^{d+1}$ that
$\mathbb F_d\hsparen{t,x,z}=F_d\hsparen{t,z}$,
let $\Omega=\hsparen{\R\times\hsbrackets{0,1}}^\N$, $\mathcal S=\mathcal B\hsparen{\Omega}$,
$\Prob=\hsparen{\mathcal N\hsparen{0,1}\otimes\operatorname{Unif}\hsparen{\hsbrackets{0,1}}}^{\otimes\N}$,
for every $d\in\N$ let $D_{\hsparen{d,1}}=D_{\hsparen{d,2}}=\N$, $D_{\hsparen{d,3}}=\R^d$,
$D_{\hsparen{d,4}}=\hsbrackets{0,T}\times\R^{d+1}$,
for every $d\in\N$, $i\in\hsset{1,2,3,4}$ let
$\phi_{\hsparen{d,i}}\colon\Omega\times D_{\hsparen{d,i}}\to\R$ and
$\varphi_{\hsparen{d,i}}\colon\Omega\times D_{\hsparen{d,i}}\to\hsset{1}$ be functions,
assume for all $d,m\in\N$, $\omega=\hsparen{\omega_1,\omega_2,\ldots}\in\Omega$,
$t\in\hsbrackets{0,T}$, $x\in\R^d$, $z\in\R^{d+1}$ that
\begin{equation}\llabel{oracles}
 \hsparen{\phi_{\hsparen{d,1}}\hsparen{\omega,m},\phi_{\hsparen{d,2}}\hsparen{\omega,m},
 \phi_{\hsparen{d,3}}\hsparen{\omega,x},\phi_{\hsparen{d,4}}\hsparen{\omega,\hsparen{t}\mathbin{\tupleconcat}z}}
 =\omega_m\mathbin{\tupleconcat}\hsparen{g_d\hsparen{x},F_d\hsparen{t,z}},
\end{equation}
and for every $d\in\N$ let $\mathcal D_d=\hsparen[\big]{\coord{\hsparen{1,1,d,d+2}}{i},1,D_{\hsparen{d,i}},\phi_{\hsparen{d,i}},\varphi_{\hsparen{d,i}}}_{i\in\hsset{1,2,3,4}}$ \cfload.
Then there exist $c\in\hsparen{0,\infty}$ and
$u_d=\hsparen{u_d\hsparen{t,x}}_{\hsparen{t,x}\in\hsbrackets{0,T}\times\R^d}
\in C\hsparen{\hsbrackets{0,T}\times\R^d,\R}$, $d\in\N$, such that
\begin{enumerate}[label=(\roman*),noitemsep]
\item\llabel{solution} it holds for all $d\in\N$ that $u_d$ is a \mildsolution\ solution of $\hsparen{\mathbb F_d,g_d}$,
\item\llabel{identity} it holds for all $d\in\N$, $t\in\hsbrackets{0,T}$, $x\in\R^d$ that
\begin{equation}\llabel{eq:spacetime:pde}
 u_d\hsparen{t,x}=\hsparen{\heatP_tg_d}\hsparen{x}
 +{\textstyle\int_0^t\hsparen[\big]{\heatP_{t-s}F_d\hsparen{s,\hsparen{u_d\hsparen{s,\cdot},\hsparen{\grad[x]{u_d}}\hsparen{s,\cdot}}}}\hsparen{x}\dd s},
\end{equation}
\item\llabel{uniqueness} it holds for all $d\in\N$, $v\in C\hsparen{\hsbrackets{0,T}\times\R^d,\R}$
with the property that $v$ is a \mildsolution\ solution of $\hsparen{\mathbb F_d,g_d}$ that $v=u_d$, and
\item\llabel{approximation} for all $d\in\N$, $\varepsilon\in\hsopenclosed{0,1}$ there exist a measurable
$U\colon\R^d\times\Omega\to\R$ and $\mathcal T\in\programspace\hsparen{\Omega,\mathcal D_d,1}$
with $\coord{\mathcal T}{3}\ge d$ such that
\begin{enumerate}[label=(\alph*),noitemsep]
\item\llabel{finite} it holds that $U$ has a \finiteseed,
\item\llabel{error} it holds that
$\sup_{x\in\R^d}\LpNorm{U\hsparen{x}-u_d\hsparen{T,x}}_{L^2\hsparen{\Prob;\R}}\le\varepsilon$, and
\item\llabel{work} for all $x\in\R^d$, $\omega\in\Omega$ there exists
$\hsparen{\ell,\mathsf p,V,\mu,\mathsf t}\in\registerrun\hsparen{\mathcal T,
 x\mathbin{\tupleconcat}\mathop{\tupleconcat}\nolimits_{j=1}^{\coord{\mathcal T}{3}-d}\hsparen{0},\omega}$
such that
$\operatorname{sel}_{\coord{\mathcal T}{3},1}\hsparen{V\hsparen{\ell},\coord{\mathcal T}{6}}
=\hsparen{U\hsparen{x,\omega}}$ and
\begin{equation}\llabel{work-bound}
 \work\hsparen{\mathop{\tupleconcat}\nolimits_{j=1}^{\ell}\hsparen{\mu\hsparen{j-1}}}
 \le c\hsparen{d+1}^2\varepsilon^{-\hsparen{3\hsparen{2-\theta}/\hsparen{1-\theta}+\eta}}.
\end{equation}
\end{enumerate}
\end{enumerate}
\cfout
\end{athm}
\begin{aproof}
\csname @cref@compressfalse\endcsname
Throughout this proof for every $d\in\N$, $i\in\hsset{1,2,\ldots,d+1}$ let
$e_{d,i}\in\R^{d+1}$ satisfy for all $j\in\hsset{1,2,\ldots,d+1}$ that
$\coord{e_{d,i}}{j}=\mathbf1_{\hsset{i}}\hsparen{j}$
and for every $d,m\in\N$ let
$P_{d,m}=\hsparen{P_{d,m,1},\ldots,P_{d,m,d+1}}\colon\hsbrackets{0,T}\times\R^{d+1}\to\R^{d+1}$
satisfy for all $t\in\hsbrackets{0,T}$, $z\in\R^{d+1}$, $i\in\hsset{1,2,\ldots,d+1}$ that
\begin{equation}\llabel{differences}
 P_{d,m,i}\hsparen{t,z}=m\hsbrackets[\bigg]{F_d\hsparen[\Big]{t,z+\frac{e_{d,i}}{m}}-F_d\hsparen{t,z}}\ifnocf.
\end{equation}
\cfload[.]
\startnewargseq
\argument{
 \lref{modulus}; \lref{differences};
 the assumption that for all $d\in\N$, $t\in\hsbrackets{0,T}$ it holds that
 $F_d\hsparen{t,\cdot}\in C^1\hsparen{\R^{d+1},\R}$;
 the fact that for all $d\in\N$, $i\in\hsset{1,2,\ldots,d+1}$, $v=\hsparen{v_1,\ldots,v_{d+1}}\in\R^{d+1}$ it holds that
 $\hsabs{e_{d,i}}=1$ and $\hsinner{e_{d,i},v}=v_i$;
 the fundamental theorem of calculus;
}{that for all $d,m\in\N$, $R\in\hsclosedopen{1,\infty}$, $t\in\hsbrackets{0,T}$, $z\in\R^{d+1}$,
$i\in\hsset{1,2,\ldots,d+1}$ with $\hsabs{z}\le R$ it holds that
\begin{equation}\llabel{gradient-continuity-estimate}
 \begin{split}
 \hsabs{P_{d,m,i}\hsparen{t,z}-\coord{\hsparen{\grad[z]{F_d}}\hsparen{t,z}}{i}}
 &\le\int_0^1\hsabs[\bigg]{\hsparen{\grad[z]{F_d}}\hsparen[\Big]{t,z+\frac{se_{d,i}}{m}}-
 \hsparen{\grad[z]{F_d}}\hsparen{t,z}}\dd s\\
 &\le\int_0^1\frac{sK_{R+1}}{m}\dd s=\frac{K_{R+1}}{2m}\dott
 \end{split}
\end{equation}}
\argument{
 \lref{differences}; \lref{gradient-continuity-estimate};
 the assumption that for all $d\in\N$, $t\in\hsbrackets{0,T}$ it holds that
 $F_d\in C\hsparen{\hsbrackets{0,T}\times\R^{d+1},\R}$, $F_d\hsparen{t,\cdot}\in C^1\hsparen{\R^{d+1},\R}$,
 $\hsabs{F_d\hsparen{t,0}}\le L_0$, and $\lipconstant\hsparen{F_d\hsparen{t,\cdot}}\le L_1$;
 the assumption that for all $d\in\N$, $t\in\hsbrackets{0,T}$, $x\in\R^d$, $z\in\R^{d+1}$ it holds that
 $\mathbb F_d\hsparen{t,x,z}=F_d\hsparen{t,z}$;
 the uniform limit theorem;
}{that for all $d\in\N$, $t\in\hsbrackets{0,T}$, $x\in\R^d$, $z\in\R^{d+1}$ it holds that
$\grad[z]{F_d}\in C\hsparen{\hsbrackets{0,T}\times\R^{d+1},\R^{d+1}}$,
$\mathbb F_d\in C\hsparen{\hsbrackets{0,T}\times\R^d\times\R^{d+1},\R}$,
$\mathbb F_d\hsparen{t,\cdot,\cdot}\in C^1\hsparen{\R^{2d+1},\R}$,
$\grad[\hsparen{x,z}]{\mathbb F_d}\in C\hsparen{\hsbrackets{0,T}\times\R^d\times\R^{d+1},\R^{2d+1}}$,
$\mathbb F_d\hsparen{t,x,z}=F_d\hsparen{t,z}$, $\hsabs{\mathbb F_d\hsparen{t,x,0}}\le L_0$,
$\lipconstant\hsparen{\mathbb F_d\hsparen{t,x,\cdot}}\le L_1$, and
\begin{equation}\llabel{lift}
 \hsparen{\grad[\hsparen{x,z}]{\mathbb F_d}}\hsparen{t,x,z}
 =\hsparen{0_{\R^d},\hsparen{\grad[z]{F_d}}\hsparen{t,z}}\dott
\end{equation}}
\argument{
 \lref{modulus}; \lref{lift};
}{that for all $d\in\N$, $R\in\hsclosedopen{1,\infty}$, $t\in\hsbrackets{0,T}$, $x\in\R^d$,
$z,v\in\R^{d+1}$ with $\max\hsset{\hsabs{z},\hsabs{v}}\le R$ it holds that
\begin{equation}\llabel{state-modulus}
 \hsabs{\hsparen{\grad[\hsparen{x,z}]{\mathbb F_d}}\hsparen{t,x,z}
 -\hsparen{\grad[\hsparen{x,z}]{\mathbb F_d}}\hsparen{t,x,v}}
 =\hsabs{\hsparen{\grad[z]{F_d}}\hsparen{t,z}-\hsparen{\grad[z]{F_d}}\hsparen{t,v}}\le K_R\hsabs{z-v}\dott
\end{equation}}
In the following for every $d\in\N$ let
$I_d=\hsparen{1}\mathbin{\tupleconcat}\mathop{\tupleconcat}\nolimits_{j=1}^{d+1}\hsparen{d+1+j}$,
let $\Phi_d\colon\Omega\times\hsparen{\hsbrackets{0,T}\times\R^{2d+1}}\to\R$ and
$\Psi_d\colon\Omega\times\hsparen{\hsbrackets{0,T}\times\R^{2d+1}}\to\hsset{1}$ satisfy for all
$t\in\hsbrackets{0,T}$, $x\in\R^d$, $z\in\R^{d+1}$ that
\begin{equation}\llabel{lifted-oracle}
 \hsparen[\big]{\Phi_d\hsparen{\cdot,\hsparen{t}\mathbin{\tupleconcat}x\mathbin{\tupleconcat}z},
 \Psi_d\hsparen{\cdot,\hsparen{t}\mathbin{\tupleconcat}x\mathbin{\tupleconcat}z}}
 =\hsparen[\big]{\phi_{\hsparen{d,4}}\hsparen{\cdot,\hsparen{t}\mathbin{\tupleconcat}z},
 \varphi_{\hsparen{d,4}}\hsparen{\cdot,\hsparen{t}\mathbin{\tupleconcat}z}},
\end{equation}
and let $\mathfrak D_d=\hsparen{\coord{\mathcal D_d}{1},\coord{\mathcal D_d}{2},\coord{\mathcal D_d}{3},
 \hsparen{2d+2,1,\hsbrackets{0,T}\times\R^{2d+1},\Phi_d,\Psi_d}}$ \cfload.
\startnewargseq
\argument{
 \cref{def:cost:register.register-selection}; \cref{def:cost:register.register-instructions};
 \cref{def:cost:register.register-transition}; \cref{def:cost:register.register-programs};
 \cref{def:cost:register.register-runs}; \cref{def:cost:register.register-input-runs};
 \lref{lifted-oracle};
 the fact that for all $d\in\N$, $\mathcal T\in\programspace\hsparen{\Omega,\mathfrak D_d,1}$,
 $\omega\in\Omega$ it holds that $\#\registerrun\hsparen{\mathcal T,0,\omega}=1$;
 the fact that for all $d\in\N$, $t\in\hsbrackets{0,T}$, $x\in\R^d$, $z\in\R^{d+1}$ it holds that
 $\operatorname{sel}_{2d+2,d+2}\hsparen{\hsparen{t}\mathbin{\tupleconcat}x\mathbin{\tupleconcat}z,I_d}
 =\hsparen{t}\mathbin{\tupleconcat}z$;
}{that for all $d\in\N$, $\mathcal T=\hsparen{\Omega,\mathfrak D_d,m,N,1,J,\hsparen{\iota_1,\iota_2,\ldots,\iota_N}}
\in\programspace\hsparen{\Omega,\mathfrak D_d,1}$ there exists
$\mathcal H=\hsparen{\Omega,\mathcal D_d,m,N,1,J,\hsparen{\nu_1,\nu_2,\ldots,\nu_N}}
\in\programspace\hsparen{\Omega,\mathcal D_d,1}$ such that for all
$l\in\hsset{1,2,\ldots,N}$, $y\in\R^m$, $\omega\in\Omega$ it holds that
\begin{equation}\llabel{instructions}
 \nu_l=\begin{cases}
 \hsparen[\big]{7,4,\operatorname{sel}_{2d+2,d+2}\hsparen{\coord{\iota_l}{3},I_d},\coord{\iota_l}{4},\coord{\iota_l}{5}}
 &\colon\hsparen{\coord{\iota_l}{1},\coord{\iota_l}{2}}=\hsparen{7,4}\\
 \iota_l&\colon\hsparen{\coord{\iota_l}{1},\coord{\iota_l}{2}}\ne\hsparen{7,4}
 \end{cases}
\end{equation}
\begin{equation}\llabel{runs}
 \text{and}\qquad
 \registerrun\hsparen{\mathcal H,y,\omega}=\registerrun\hsparen{\mathcal T,y,\omega}\dott
\end{equation}}
\argument{
 \lref{oracles}; \lref{lift}; \lref{state-modulus}; \lref{lifted-oracle}; \lref{instructions}; \lref{runs};
 the assumption that $T,\eta\in\hsparen{0,\infty}$;
 the assumption that $\theta\in\hsclosedopen{0,1}$;
 the assumption that for all $d\in\N$ it holds that $g_d\in C\hsparen{\R^d,\R}$,
 $\supnorm{g_d}_\infty\le G_0$, and $\lipconstant\hsparen{g_d}\le G_1$;
 \cref{thm:spacetime} (applied with $T\curvearrowleft T$, $L_0\curvearrowleft L_0$, $L_1\curvearrowleft L_1$,
 $L_2\curvearrowleft0$, $G_0\curvearrowleft G_0$, $G_1\curvearrowleft G_1$,
 $\hsparen{K_R}_{R\in\R}\curvearrowleft\hsparen{K_R}_{R\in\R}$,
 $\hsparen{g_d}_{d\in\N}\curvearrowleft\hsparen{g_d}_{d\in\N}$,
 $\hsparen{F_d}_{d\in\N}\curvearrowleft\hsparen{\mathbb F_d}_{d\in\N}$,
 $\theta\curvearrowleft\theta$, $\eta\curvearrowleft\eta$,
 $\hsparen{\Omega,\mathcal S,\Prob}\curvearrowleft\hsparen{\Omega,\mathcal S,\Prob}$,
 $\hsparen{D_{\hsparen{d,i}},\phi_{\hsparen{d,i}},\varphi_{\hsparen{d,i}}}_{d\in\N,\,i\in\hsset{1,2,3,4}}
 \curvearrowleft\allowbreak\hsparen{\coord{\coord{\mathfrak D_d}{i}}{3},\coord{\coord{\mathfrak D_d}{i}}{4},\coord{\coord{\mathfrak D_d}{i}}{5}}_{d\in\N,\,i\in\hsset{1,2,3,4}}$,
 $\hsparen{\mathcal D_d}_{d\in\N}\curvearrowleft\hsparen{\mathfrak D_d}_{d\in\N}$
 in the notation of \cref{thm:spacetime});
}{\cref{cor:spacetime:time.solution,cor:spacetime:time.identity,cor:spacetime:time.uniqueness,cor:spacetime:time.approximation}\dott}
\end{aproof}

\begin{athm}{corollary}{cor:cost:sharp}
Assume \cref{set:cost:work}, let $T,\eta\in\hsparen{0,\infty}$, $\theta\in\hsparen{0,1}$, $L_0,L_1,G_0,G_1\in\R$,
for every $R\in\R$ let $K_R\in\R$,
for every $d\in\N$ let $g_d\in C\hsparen{\R^d,\R}$, $F_d\in C^1\hsparen{\R^{d+1},\R}$ satisfy
$\supnorm{g_d}_\infty\le G_0$, $\lipconstant\hsparen{g_d}\le G_1$, $\hsabs{F_d\hsparen{0}}\le L_0$, and
$\lipconstant\hsparen{F_d}\le L_1$,
assume for all $d\in\N$, $R\in\hsclosedopen{1,\infty}$, $v,w\in\R^{d+1}$
with $\max\hsset{\hsabs{v},\hsabs{w}}\le R$ that
\begin{equation}\llabel{modulus}
 \hsabs{\hsparen{\grad{F_d}}\hsparen{v}-\hsparen{\grad{F_d}}\hsparen{w}}\le K_R\hsabs{v-w},
\end{equation}
for every $d\in\N$ let $u_d\colon\hsbrackets{0,T}\times\R^d\to\R$ be a \mildsolution\ solution of $\hsparen{F_d,g_d}$,
let $\Omega=\hsparen{\R\times\hsbrackets{0,1}}^\N$, $\mathcal S=\mathcal B\hsparen{\Omega}$,
$\Prob=\hsparen{\mathcal N\hsparen{0,1}\otimes\operatorname{Unif}\hsparen{\hsbrackets{0,1}}}^{\otimes\N}$,
for every $d\in\N$ let $D_{\hsparen{d,1}}=D_{\hsparen{d,2}}=\N$, $D_{\hsparen{d,3}}=\R^d$, $D_{\hsparen{d,4}}=\R^{d+1}$,
for every $d\in\N$, $i\in\hsset{1,2,3,4}$ let
$\phi_{\hsparen{d,i}}\colon\Omega\times D_{\hsparen{d,i}}\to\R$ and
$\varphi_{\hsparen{d,i}}\colon\Omega\times D_{\hsparen{d,i}}\to\hsset{1}$ be functions,
assume for all $d,m\in\N$, $\omega=\hsparen{\omega_1,\omega_2,\ldots}\in\Omega$,
$x\in\R^d$, $z\in\R^{d+1}$ that
\begin{equation}\llabel{oracles}
 \hsparen{\phi_{\hsparen{d,1}}\hsparen{\omega,m},\phi_{\hsparen{d,2}}\hsparen{\omega,m},
 \phi_{\hsparen{d,3}}\hsparen{\omega,x},\phi_{\hsparen{d,4}}\hsparen{\omega,z}}
 =\omega_m\mathbin{\tupleconcat}\hsparen{g_d\hsparen{x},F_d\hsparen{z}},
\end{equation}
and for every $d\in\N$ let
$\mathcal D_d=\hsparen[\big]{\coord{\hsparen{1,1,d,d+1}}{i},1,D_{\hsparen{d,i}},\phi_{\hsparen{d,i}},\varphi_{\hsparen{d,i}}}_{i\in\hsset{1,2,3,4}}$ \cfload.
Then there exists $c\in\hsparen{0,\infty}$ such that for all $d\in\N$, $\varepsilon\in\hsopenclosed{0,1}$
there exist a measurable $\hsparen{U_1,U_2,U_3}\colon\R^d\times\Omega\to\R^3$ and
$\mathcal T_i\in\programspace\hsparen{\Omega,\mathcal D_d,1}$, $i\in\hsset{1,2,3}$,
with $\min_{i\in\hsset{1,2,3}}\coord{\mathcal T_i}{3}\ge d$ such that
\begin{enumerate}[label=(\roman*),noitemsep]
\item\llabel{finite} it holds for all $i\in\hsset{1,2,3}$ that $U_i$ has a \finiteseed,
\item\llabel{error} it holds for all $i\in\hsset{1,2,3}$ that
$\sup_{x\in\R^d}\LpNorm{U_i\hsparen{x}-u_d\hsparen{T,x}}_{L^2\hsparen{\Prob;\R}}\le\varepsilon$, and
\item\llabel{evaluation} for all $x\in\R^d$, $\omega\in\Omega$ there exist
$\hsparen{\ell_i,\mathsf p_i,V_i,\mu_i,\mathsf t_i}\in\registerrun\hsparen{\mathcal T_i,
 x\mathbin{\tupleconcat}\mathop{\tupleconcat}\nolimits_{j=1}^{\coord{\mathcal T_i}{3}-d}\hsparen{0},\omega}$,
$i\in\hsset{1,2,3}$, such that
\begin{enumerate}[label=(\alph*),noitemsep]
\item\llabel{output} it holds for all $i\in\hsset{1,2,3}$ that
$\operatorname{sel}_{\coord{\mathcal T_i}{3},1}\hsparen{V_i\hsparen{\ell_i},\coord{\mathcal T_i}{6}}
=\hsparen{U_i\hsparen{x,\omega}}$,
\item\llabel{fixed} it holds that
$\work\hsparen{\mathop{\tupleconcat}\nolimits_{j=1}^{\ell_1}\hsparen{\mu_1\hsparen{j-1}}}
 +d{\textstyle\sum_{j=0}^{\ell_1-1}\mathbf1_{\hsset{\hsparen{1,4}}}\hsparen{\mathsf t_1\hsparen{j}}}
 \le c\hsparen{d+1}^2\varepsilon^{-\hsparen{3\hsparen{2-\theta}/\hsparen{1-\theta}+\eta}}$,
\item\llabel{optimized} it holds that
$\work\hsparen{\mathop{\tupleconcat}\nolimits_{j=1}^{\ell_2}\hsparen{\mu_2\hsparen{j-1}}}
 +d{\textstyle\sum_{j=0}^{\ell_2-1}\mathbf1_{\hsset{\hsparen{1,4}}}\hsparen{\mathsf t_2\hsparen{j}}}
 \le c\hsparen{d+1}^2\varepsilon^{-\hsparen{6+\eta}}$, and
\item\llabel{three-halves} it holds that
$\work\hsparen{\mathop{\tupleconcat}\nolimits_{j=1}^{\ell_3}\hsparen{\mu_3\hsparen{j-1}}}
 +d{\textstyle\sum_{j=0}^{\ell_3-1}\mathbf1_{\hsset{\hsparen{1,4}}}\hsparen{\mathsf t_3\hsparen{j}}}
 \le c\hsparen{d+1}^2\varepsilon^{-\hsparen{9+\eta}}$.
\end{enumerate}
\end{enumerate}
\cfout
\end{athm}
\begin{aproof}
\csname @cref@compressfalse\endcsname
Throughout this proof let $a=\hsparen{a_1,a_2,a_3}$, $b=\hsparen{b_1,b_2,b_3}\in\R^3$ satisfy
\begin{equation}\llabel{parameters}
 a=\hsparen[\bigg]{\theta,\frac{\eta}{6+\eta},\frac12}
 \qquad\text{and}\qquad
 b=\hsparen[\bigg]{\eta,\frac\eta2,\eta}
\end{equation}
and for every $d\in\N$ let
$I_d=\mathop{\tupleconcat}\nolimits_{j=1}^{d+1}\hsparen{d+1+j}$,
let $\Phi_d\colon\Omega\times\hsparen{\hsbrackets{0,T}\times\R^{2d+1}}\to\R$ and
$\Psi_d\colon\Omega\times\hsparen{\hsbrackets{0,T}\times\R^{2d+1}}\to\hsset{1}$ satisfy for all
$t\in\hsbrackets{0,T}$, $x\in\R^d$, $z\in\R^{d+1}$ that
\begin{equation}\llabel{lifted-oracle}
 \hsparen[\big]{\Phi_d\hsparen{\cdot,\hsparen{t}\mathbin{\tupleconcat}x\mathbin{\tupleconcat}z},
 \Psi_d\hsparen{\cdot,\hsparen{t}\mathbin{\tupleconcat}x\mathbin{\tupleconcat}z}}
 =\hsparen[\big]{\phi_{\hsparen{d,4}}\hsparen{\cdot,z},\varphi_{\hsparen{d,4}}\hsparen{\cdot,z}},
\end{equation}
and let $\mathfrak D_d=\hsparen{\coord{\mathcal D_d}{1},\coord{\mathcal D_d}{2},\coord{\mathcal D_d}{3},
 \hsparen{2d+2,1,\hsbrackets{0,T}\times\R^{2d+1},\Phi_d,\Psi_d}}$ \cfload.
\startnewargseq
\argument{
 the assumption that for all $d\in\N$ it holds that $F_d\in C^1\hsparen{\R^{d+1},\R}$,
 $\hsabs{F_d\hsparen{0}}\le L_0$, and $\lipconstant\hsparen{F_d}\le L_1$;
 the fact that for all $d\in\N$, $t\in\hsbrackets{0,T}$, $x\in\R^d$, $z\in\R^{d+1}$ it holds that
 $\spacetimeextension{F_d}\hsparen{t,x,z}=F_d\hsparen{z}$;
}{that for all $d\in\N$, $t\in\hsbrackets{0,T}$, $x\in\R^d$, $z\in\R^{d+1}$ it holds that
$\spacetimeextension{F_d}\in C\hsparen{\hsbrackets{0,T}\times\R^d\times\R^{d+1},\R}$,
$\spacetimeextension{F_d}\hsparen{t,\cdot,\cdot}\in C^1\hsparen{\R^{2d+1},\R}$,
$\grad[\hsparen{x,z}]{\spacetimeextension{F_d}}\in
C\hsparen{\hsbrackets{0,T}\times\R^d\times\R^{d+1},\R^{2d+1}}$,
$\hsabs{\spacetimeextension{F_d}\hsparen{t,x,0}}\le L_0$,
$\lipconstant\hsparen{\spacetimeextension{F_d}\hsparen{t,x,\cdot}}\le L_1$, and
\begin{equation}\llabel{extension}
 \hsparen{\grad[\hsparen{x,z}]{\spacetimeextension{F_d}}}\hsparen{t,x,z}
 =\hsparen{0_{\R^d},\hsparen{\grad{F_d}}\hsparen{z}}\dott
\end{equation}}
\argument{
 \lref{modulus}; \lref{extension};
}{that for all $d\in\N$, $R\in\hsclosedopen{1,\infty}$, $t\in\hsbrackets{0,T}$, $x\in\R^d$,
$z,v\in\R^{d+1}$ with $\max\hsset{\hsabs{z},\hsabs{v}}\le R$ it holds that
\begin{equation}\llabel{state-modulus}
 \hsabs{\hsparen{\grad[\hsparen{x,z}]{\spacetimeextension{F_d}}}\hsparen{t,x,z}
 -\hsparen{\grad[\hsparen{x,z}]{\spacetimeextension{F_d}}}\hsparen{t,x,v}}
 =\hsabs{\hsparen{\grad{F_d}}\hsparen{z}-\hsparen{\grad{F_d}}\hsparen{v}}\le K_R\hsabs{z-v}\dott
\end{equation}}
\argument{
 \cref{def:cost:register.register-instructions}; \cref{def:cost:register.register-transition};
 \cref{def:cost:register.register-programs}; \cref{def:cost:register.register-input-runs};
}{that for all $d,m,N\in\N$, $j\in\hsset{1,2,\ldots,m}$,
$\xi\in\hsparen{\coord{\registermodel\hsparen{\Omega,\mathcal D_d,m,N}}{1}}^N$,
$\omega\in\Omega$ it holds that
\begin{equation}\llabel{zero-input}
 \#\registerrun\hsparen{\hsparen{\Omega,\mathcal D_d,m,N,1,\hsparen{j},\xi},0,\omega}\le1\dott
\end{equation}}
\argument{
 \cref{def:cost:register.register-selection}; \cref{def:cost:register.register-instructions};
 \cref{def:cost:register.register-transition}; \cref{def:cost:register.register-programs};
 \cref{def:cost:register.register-runs}; \cref{def:cost:register.register-input-runs};
 \lref{lifted-oracle}; \lref{zero-input};
 the fact that for all $d\in\N$, $\mathcal H\in\programspace\hsparen{\Omega,\mathfrak D_d,1}$,
 $\omega\in\Omega$ it holds that $\#\registerrun\hsparen{\mathcal H,0,\omega}=1$;
 the fact that for all $d\in\N$, $t\in\hsbrackets{0,T}$, $x\in\R^d$, $z\in\R^{d+1}$ it holds that
 $\operatorname{sel}_{2d+2,d+1}\hsparen{\hsparen{t}\mathbin{\tupleconcat}x\mathbin{\tupleconcat}z,I_d}=z$;
}{that for all $d\in\N$, $\mathcal H=\hsparen{\Omega,\mathfrak D_d,m,N,1,J,\hsparen{\iota_1,\iota_2,\ldots,\iota_N}}
\in\programspace\hsparen{\Omega,\mathfrak D_d,1}$ there exists
$\mathcal A=\hsparen{\Omega,\mathcal D_d,m,N,1,J,\hsparen{\nu_1,\nu_2,\ldots,\nu_N}}
\in\programspace\hsparen{\Omega,\mathcal D_d,1}$ such that for all
$l\in\hsset{1,2,\ldots,N}$, $y\in\R^m$, $\omega\in\Omega$ it holds that
\begin{equation}\llabel{instructions}
 \nu_l=\begin{cases}
 \hsparen[\big]{7,4,\operatorname{sel}_{2d+2,d+1}\hsparen{\coord{\iota_l}{3},I_d},\coord{\iota_l}{4},\coord{\iota_l}{5}}
 &\colon\hsparen{\coord{\iota_l}{1},\coord{\iota_l}{2}}=\hsparen{7,4}\\
 \iota_l&\colon\hsparen{\coord{\iota_l}{1},\coord{\iota_l}{2}}\ne\hsparen{7,4}
 \end{cases}
\end{equation}
\begin{equation}\llabel{runs}
 \text{and}\qquad
 \registerrun\hsparen{\mathcal H,y,\omega}\subseteq\registerrun\hsparen{\mathcal A,y,\omega}\dott
\end{equation}}
\argument{
 \lref{parameters};
 the assumption that $\theta\in\hsparen{0,1}$;
 the assumption that $\eta>0$;
}{that $a\in\hsparen{0,1}^3$, $b\in\hsparen{0,\infty}^3$, and
\begin{equation}\llabel{powers}
 \hsparen[\bigg]{\frac{3\hsparen{2-a_1}}{1-a_1}+b_1,
 \frac{3\hsparen{2-a_2}}{1-a_2}+b_2,\frac{3\hsparen{2-a_3}}{1-a_3}+b_3}
 =\hsparen[\bigg]{\frac{3\hsparen{2-\theta}}{1-\theta}+\eta,6+\eta,9+\eta}\dott
\end{equation}}
\argument{
 \cref{def:analytic:mild-h.identity}; \lref{oracles}; \lref{lifted-oracle};
 \lref{extension}; \lref{state-modulus}; \lref{instructions}; \lref{runs}; \lref{powers};
 the assumption that $T>0$;
 the assumption that for all $d\in\N$ it holds that $g_d\in C\hsparen{\R^d,\R}$,
 $\supnorm{g_d}_\infty\le G_0$, and $\lipconstant\hsparen{g_d}\le G_1$;
 the assumption that for all $d\in\N$ it holds that $u_d$ is a \mildsolution\ solution of $\hsparen{F_d,g_d}$;
 the fact that for all $d\in\N$, $t\in\hsbrackets{0,T}$, $x\in\R^d$, $z\in\R^{d+1}$ it holds that
 $\spacetimeextension{\spacetimeextension{F_d}}\hsparen{t,x,z}=\spacetimeextension{F_d}\hsparen{t,x,z}=F_d\hsparen{z}$;
 \cref{thm:spacetime.uniqueness,thm:spacetime.approximation} in \cref{thm:spacetime}
 (applied for every $h\in\hsset{1,2,3}$ with
 $T\curvearrowleft T$, $L_0\curvearrowleft L_0$, $L_1\curvearrowleft L_1$, $L_2\curvearrowleft0$,
 $G_0\curvearrowleft G_0$, $G_1\curvearrowleft G_1$,
 $\hsparen{K_R}_{R\in\R}\curvearrowleft\hsparen{K_R}_{R\in\R}$,
 $\hsparen{g_d}_{d\in\N}\curvearrowleft\hsparen{g_d}_{d\in\N}$,
 $\hsparen{F_d}_{d\in\N}\curvearrowleft\hsparen{\spacetimeextension{F_d}}_{d\in\N}$,
 $\theta\curvearrowleft a_h$, $\eta\curvearrowleft b_h$,
 $\hsparen{\Omega,\mathcal S,\Prob}\curvearrowleft\hsparen{\Omega,\mathcal S,\Prob}$,
 $\hsparen{D_{\hsparen{d,i}},\phi_{\hsparen{d,i}},\varphi_{\hsparen{d,i}}}_{d\in\N,\,i\in\hsset{1,2,3,4}}
 \curvearrowleft\allowbreak\hsparen{\coord{\coord{\mathfrak D_d}{i}}{3},\coord{\coord{\mathfrak D_d}{i}}{4},\coord{\coord{\mathfrak D_d}{i}}{5}}_{d\in\N,\,i\in\hsset{1,2,3,4}}$,
 $\hsparen{\mathcal D_d}_{d\in\N}\curvearrowleft\hsparen{\mathfrak D_d}_{d\in\N}$
 in the notation of \cref{thm:spacetime});
}{\cref{cor:cost:sharp.finite,cor:cost:sharp.error,cor:cost:sharp.evaluation}\dott}
\end{aproof}

\begin{athm}{setting}{set:cost:explicit}
Assume \cref{set:cost:work}, let $T,L_1,L_2,L_3\in\hsparen{0,\infty}$,
$\mathfrak{r}\in\hsclosedopen{1+e^{L_2T}\hsparen{T+2}L_1,\infty}$,
$\mathfrak R\in\hsclosedopen{1+2L_1+\hsparen{2T+1}\hsparen{L_1+2\mathfrak{r}L_2},\infty}$,
for every $d\in\N$ let
$u_d=\hsparen{u_d\hsparen{t,x}}_{\hsparen{t,x}\in\hsbrackets{0,T}\times\R^d}
\in C^{1,2}\hsparen{\hsbrackets{0,T}\times\R^d,\R}$ be bounded
and let $F_d\in C^1\hsparen{\R^{d+1},\R}$, $\varphi_d,f_d\in C\hsparen{\R^{d+1},\R}$,
$\psi_d\in C\hsparen{\R^{d+1},\R^{d+1}}$ satisfy for all
$t\in\hsbrackets{0,T}$, $x,y\in\R^d$, $v,w,z\in\R^{d+1}$
with $\max\hsset{\hsabs{v},\hsabs{w}}\le2\mathfrak{r}$ that
\begin{equation}\llabel{eq:cost:scheme:pde}
 \hsparen{\partial_t u_d}\hsparen{t,x}=\hsparen{\Delta_x u_d}\hsparen{t,x}
 +F_d\hsparen{u_d\hsparen{t,x},\hsparen{\grad[x]{u_d}}\hsparen{t,x}},
\end{equation}
\begin{equation}\llabel{eq:cost:scheme:data}
 \hsabs{u_d\hsparen{0,x}}+\hsabs{F_d\hsparen{0}}\le L_1,\qquad
 \hsabs{u_d\hsparen{0,x}-u_d\hsparen{0,y}}\le L_1\hsabs{x-y},
\end{equation}
\begin{equation}\llabel{eq:cost:scheme:lipschitz}
 \hsabs{F_d\hsparen{v}-F_d\hsparen{w}}\le L_2\hsabs{v-w},\qquad
 \hsabs{\hsparen{\grad{F_d}}\hsparen{v}-\hsparen{\grad{F_d}}\hsparen{w}}\le L_3\hsabs{v-w},
\end{equation}
\begin{equation}\llabel{eq:cost:scheme:cutoff}
 \varphi_d\hsparen{z}=\clip_{0,1}\hsparen[\Bigg]{\frac{\hsabs{z}^2-\mathfrak{r}^2}{3\mathfrak{r}^2}},\qquad
 f_d\hsparen{z}=\hsbrackets{1-10\hsparen{\varphi_d\hsparen{z}}^3+15\hsparen{\varphi_d\hsparen{z}}^4-6\hsparen{\varphi_d\hsparen{z}}^5}F_d\hsparen{z},
\end{equation}
\begin{equation}\llabel{eq:cost:scheme:clamp}
 \text{and}\qquad \psi_d\hsparen{z}=z\min\hsset[\Bigg]{1,\frac{2\mathfrak R^2}{\mathfrak R^2+\hsabs{z}^2}},
\end{equation}
for every $n\in\N$ let $\nu_n,\chi_n\in\N$ satisfy
\begin{equation}\llabel{eq:cost:scheme:allocations}
 \nu_n=\max\hsset{j\in\N\colon j!\le n}
 \qquad\text{and}\qquad
 \chi_n=\min\hsset{j\in\hsset{1,3,5,\ldots}\colon 2^j\ge n^2},
\end{equation}
let $\Theta=\bigcup_{k=1}^{\infty}\hsparen{\N_0}^k$,
let $\hsparen{\Omega,\mathcal F,\Prob}$ be a probability space,
for every $\theta\in\Theta$ let $R^\theta\colon\Omega\to\hsparen{0,1}$ be a \RV\
and for every $d\in\N$ let $\xi_d^\theta\colon\Omega\to\R^d\backslash\hsset{0}$ be a \RV,
assume for all $d\in\N$, $\theta\in\Theta$ that
\begin{equation}\llabel{seed-marginals}
 \hsparen{\xi_d^\theta}_*\hsparen{\Prob}=\mathcal N\hsparen{0,1}^{\otimes d}\big|_{\mathcal B\hsparen{\R^d\backslash\hsset{0}}}
 \qquad\text{and}\qquad
 \hsparen{R^\theta}_*\hsparen{\Prob}=\operatorname{Unif}\hsparen{\hsparen{0,1}},
\end{equation}
assume that $\xi_d^\theta$, $\hsparen{d,\theta}\in\N\times\Theta$, are independent,
assume that $R^\theta$, $\theta\in\Theta$, are independent,
assume that $\hsparen{\xi_d^\theta}_{\hsparen{d,\theta}\in\N\times\Theta}$ and $\hsparen{R^\theta}_{\theta\in\Theta}$ are independent,
for every $d,n,m\in\N$, $g\in C\hsparen{\R^m,\R}$ let
$\Phi_{d,n,m}^{g}\colon\R^m\times\R^m\to\R^{m+1}$ satisfy for all $v,w\in\R^m$ that
\begin{equation}\llabel{eq:cost:scheme:observation}
 \textstyle \Phi_{d,n,m}^{g}\hsparen{v,w}
 =\frac12\sum_{z\in\hsset{-1,1}}
 g\hsparen[\Big]{v+\frac{zw}{n\hsparen{d+1}}}\hsparen{1,zn\hsparen{d+1}w},
\end{equation}
for every $d,n,i\in\N$, $\theta\in\Theta$ let
$\hsparen{\mathsf a_{d,n,i}^\theta,\mathsf b_{d,n,i}^\theta,\mathsf c_{d,n,i}^\theta}
\colon\R^{d+1}\times\Omega\to\R^2\times\R^d$ satisfy for all $z\in\R^{d+1}$ that
\begin{equation}\llabel{eq:cost:scheme:paired-observation}
 \hsparen{\mathsf a_{d,n,i}^\theta\hsparen{z},\mathsf b_{d,n,i}^\theta\hsparen{z},\mathsf c_{d,n,i}^\theta\hsparen{z}}
 =\Phi_{d,n,d+1}^{f_d}\hsparen{\psi_d\hsparen{z},\xi_{d+1}^{\hsparen{3,i}\mathbin{\tupleconcat}\theta}},
\end{equation}
for every $d,n\in\N$, $\theta\in\Theta$ let
$\mathcal A_{d,n}^\theta\colon\R^d\times\Omega\to\R^{d+1}$ and
$\mathcal H_{d,n}^\theta\colon\R^{d+1}\times\Omega\to\R^{2d+1}$ satisfy for all
$x\in\R^d$, $z\in\R^{d+1}$, $w=\hsparen{w_1,w_2}\in\R\times\R^d$ with $w=\psi_d\hsparen{z}$ that
\begin{equation}\llabel{eq:cost:scheme:observations}
 \textstyle \mathcal A_{d,n}^\theta\hsparen{x}
 =\frac{1}{2d}\sum_{i=1}^{2d}\Phi_{d,n,d}^{u_d\hsparen{0,\cdot}}\hsparen{x,\xi_d^{\hsparen{2,i}\mathbin{\tupleconcat}\theta}}
\end{equation}
\begin{equation}\llabel{eq:cost:scheme:coefficient-map}
 \textstyle\text{and}\qquad
 \mathcal H_{d,n}^\theta\hsparen{z}=\frac{1}{2d}\sum_{i=1}^{2d}
 \hsparen[\big]{\mathsf c_{d,n,i}^\theta\hsparen{z},
 \mathsf a_{d,n,i}^\theta\hsparen{z}-\hsinner{w_2,\mathsf c_{d,n,i}^\theta\hsparen{z}},
 \mathsf b_{d,n,i}^\theta\hsparen{z}w_2},
\end{equation}
for every $n,i\in\N$, $\theta\in\Theta$ let $\Psi_{n,i}^\theta\colon\Omega\to\N_0$ satisfy
\begin{equation}\llabel{eq:cost:scheme:time}
 \Psi_{n,i}^\theta=\min\hsparen[\big]{\hsset{a\in\N_0\colon 64\nu_n R^{\hsparen{i,a}\mathbin{\tupleconcat}\theta}>32\nu_n-1}
 \cup\hsset{\hsceil{n^{17/5}}+1}},
\end{equation}
for every $\theta\in\Theta$ let $\hsparen{\alpha^\theta,\beta^\theta}\colon\Omega\to\R^2$
satisfy for all $v,w\in\R^\Omega$ with $\hsparen{v,w}=\xi_2^{\hsparen{4}\mathbin{\tupleconcat}\theta}$ that
\begin{equation}\llabel{eq:cost:scheme:angles}
 \hsparen{\alpha^\theta,\beta^\theta}=\frac{\hsparen{\hsabs{v^2-w^2},2\hsabs{vw}}}{v^2+w^2}
\end{equation}
and for every $d\in\N$ let $X_d^\theta\colon\R^{d+1}\times\Omega\to\R^{d+1}$
satisfy for all $\tau\in\R$, $x\in\R^d$ that
$X_d^\theta\hsparen{\tau,x}=\hsparen{\tau\alpha^\theta,x+\sqrt2\tau\beta^\theta \xi_d^{\hsparen{1}\mathbin{\tupleconcat}\theta}}$,
for every $n\in\N$, $j\in\mathbb Z$, $\theta\in\Theta$ let $\mathsf W_{n,j}^\theta\in\hsparen{\N_0}^\Omega$
and for every $d\in\N$, $\ell\in\mathbb Z$ let
$\mathsf B_{d,n,j}^{\theta,\ell}\colon\R^{2d+1}\times\Omega\to\R^{d+\min\hsset{1,\hsabs{\ell}}}$ and
$P_{d,n,j,\ell}^\theta\colon\R^{d+1}\times\Omega\to\R^{2d+1}$ be functions,
assume for all $d,n,j\in\N$, $\ell\in\N_0$, $k\in\hsset{0,1}$,
$\theta\in\Theta$, $\tau\in\R$, $x,e\in\R^d$ that
\begin{equation}\llabel{eq:cost:scheme:empirical-coefficients}
 \textstyle \mathsf B_{d,n,0}^{\theta,1+k}=0,\quad P_{d,n,j,-\ell-1}^\theta=0,\quad
 P_{d,n,j,\ell}^\theta\hsparen{\tau,x}
 =\frac{1}{2^\ell}\sum_{i=1}^{2^\ell}\mathcal H_{d,n}^{\theta\mathbin{\tupleconcat}\hsparen{0,i}}
 \hsparen[\Big]{\frac{1}{2^\ell}\sum_{a=1}^{2^\ell}\mathsf B_{d,n,j-1}^{\theta\mathbin{\tupleconcat}\hsparen{1,a},1}\hsparen{\tau,x,0}},
\end{equation}
\begin{equation}\llabel{eq:cost:scheme:coefficients}
 \begin{aligned}
 &\hsparen{\mathsf B_{d,n,j}^{\theta,0}\hsparen{\tau,x,e},\mathsf B_{d,n,j}^{\theta,-1}\hsparen{\tau,x,e}}\\
 &\quad=\frac{64\nu_n}{\hsparen{32\nu_n+1}\hsceil{\hsparen{\nu_n}^{5/4}}}
 \sum_{i=1}^{\hsceil{\hsparen{\nu_n}^{5/4}}}
 \hsparen[\Bigg]{\frac{64\nu_n}{32\nu_n-1}}^{\Psi_{n,i}^{\theta\mathbin{\tupleconcat}\hsparen{1}}}
 \sum_{z=0}^1\hsparen{-1}^z
 P_{d,n,j,\Psi_{n,i}^{\theta\mathbin{\tupleconcat}\hsparen{1}}-z}^{\theta\mathbin{\tupleconcat}\hsparen{1,2+z,i}}\hsparen{X_d^\theta\hsparen{\tau,x}},
 \end{aligned}
\end{equation}
\begin{equation}\llabel{eq:cost:scheme:state-recursion}
 \begin{aligned}
 &\text{and}\qquad \hsparen{\sqrt2}^k\mathsf B_{d,n,j}^{\theta,1+k}\hsparen{\tau,x,e}
 =\hsparen[\big]{\hsinner{e,\xi_d^{\hsparen{0}\mathbin{\tupleconcat}\theta}}}^k
 \mathcal A_{d,n}^{\theta\mathbin{\tupleconcat}\hsparen{0}}\hsparen{x+\sqrt2\tau \xi_d^{\hsparen{0}\mathbin{\tupleconcat}\theta}}\\
 &\qquad+\pi\tau\hsparen{\beta^\theta}^{1-k}\hsparen[\big]{\hsinner{e,\xi_d^{\hsparen{1}\mathbin{\tupleconcat}\theta}}}^k
 \hsbrackets[\big]{\tau\alpha^\theta\mathsf B_{d,n,j}^{\theta,-1}\hsparen{\tau,x,0}
 +\mathsf B_{d,n,j-1}^{\theta\mathbin{\tupleconcat}\hsparen{2},2}\hsparen{X_d^\theta\hsparen{\tau,x},\mathsf B_{d,n,j}^{\theta,0}\hsparen{\tau,x,0}}},
 \end{aligned}
\end{equation}
assume for all $n,j\in\N$, $\ell\in\N_0$, $\theta\in\Theta$ that $\mathsf W_{n,-\ell}^\theta=0$ and
\begin{equation}\llabel{eq:cost:scheme:charge-recursion}
 \textstyle\mathsf W_{n,j}^\theta=1+\min\hsset[\bigg]{\hsceil{n^{17/5}},
 \mathsf W_{n,j-1}^{\theta\mathbin{\tupleconcat}\hsparen{2}}+
 \sum\limits_{i=1}^{\hsceil{\hsparen{\nu_n}^{5/4}}}\hsbrackets[\bigg]{2^{3+\Psi_{n,i}^{\theta\mathbin{\tupleconcat}\hsparen{1}}}+
 \sum_{s=2}^3\sum_{a=1}^{\hsfloor[\big]{2^{\Psi_{n,i}^{\theta\mathbin{\tupleconcat}\hsparen{1}}+2-s}}}
 \mathsf W_{n,j-1}^{\theta\mathbin{\tupleconcat}\hsparen{1,s,i,1,a}}}},
\end{equation}
for every $d,n,\mu\in\N$, $x\in\R^d$ let $U_{d,n}^{\mu,x}\colon\Omega\to\R$ satisfy
\begin{equation}\llabel{eq:cost:scheme:output}
 \textstyle U_{d,n}^{\mu,x}=\frac{1}{\hsceil{n^{9/8}}}
 \hsbrackets[\Big]{\sum_{i=1}^{\hsceil{n^{9/8}}}
 \hsbrackets[\big]{\mathsf B_{d,n,\nu_n}^{\hsparen{\mu,i},1}\hsparen{\sqrt{T},x,0}}_1}
 \mathbf1_{\hsbrackets{0,\hsceil{n^{17/5}}}}\hsparen[\Big]{\sum_{i=1}^{\hsceil{n^{9/8}}}\mathsf W_{n,\nu_n}^{\hsparen{\mu,i}}},
\end{equation}
let $\mathcal I=\hsset{1,2}\cup\hsparen{\hsset{3}\times\Theta}
\cup\hsset{\hsparen{a,m,j,\theta}\in\hsset{4}\times\N^2\times\Theta\colon j\le m}$,
for every $d\in\N$, $i\in\mathcal I$ let $k_{\hsparen{d,i}}\in\N_0$,
$D_{\hsparen{d,i}}\in\hsset{\R^d,\R^{d+1},\hsset{\varnothing}}$ satisfy
\begin{equation}\llabel{oracle-inputs}
 \hsparen{k_{\hsparen{d,i}},D_{\hsparen{d,i}}}
 =\begin{cases}
 \hsparen{d,\R^d}&\colon i=1\\
 \hsparen{d+1,\R^{d+1}}&\colon i=2\\
 \hsparen{0,\hsset{\varnothing}}&\colon i\in\mathcal I\backslash\hsset{1,2}
 \end{cases}
\end{equation}
and let $\phi_{\hsparen{d,i}}\colon\Omega\times D_{\hsparen{d,i}}\to\R^1$ satisfy for all $\omega\in\Omega$, $y\in D_{\hsparen{d,i}}$ that
\begin{equation}\llabel{scalar-oracles}
 \phi_{\hsparen{d,i}}\hsparen{\omega,y}=
 \begin{cases}
 \hsparen{u_d\hsparen{0,y}}&\colon i=1\\
 \hsparen{F_d\hsparen{y}}&\colon i=2\\
 \hsparen{R^{\coord{i}{2}}\hsparen{\omega}}&\colon i\in\hsset{3}\times\Theta\\
 \hsparen{\coord{\xi_{\coord{i}{2}}^{\coord{i}{4}}\hsparen{\omega}}{\coord{i}{3}}}
 &\colon i\in\hsset{4}\times\N^2\times\Theta,
 \end{cases}
\end{equation}
and for every $d\in\N$ let
$\mathfrak D_d=\hsparen{k_{\hsparen{d,i}},1,D_{\hsparen{d,i}},\phi_{\hsparen{d,i}},
\hsparen{\Omega\times D_{\hsparen{d,i}}\ni\hsparen{\omega,y}\mapsto1\in\hsbrackets{0,\infty}}}_{i\in\mathcal I}$ \cfload.
\end{athm}

\begin{athm}{corollary}{cor:cost:autonomous-explicit}
Assume \cref{set:cost:explicit}, let $\Pi\in\hsset{\mathrm{id}_{\R},\clip_{-\mathfrak R,\mathfrak R}}$
and for every $d,n\in\N$, $x\in\R^d$ let $\mathbb{U}_{d,n}^x\colon\Omega\to\R$ satisfy for all $\omega\in\Omega$ that
\begin{equation}\llabel{eq:cost:optional-clipping-output}
 \mathbb{U}_{d,n}^x\hsparen{\omega}=\Pi\hsparen[\Bigg]{
 \min_{J\subseteq\N\cap\hsbrackets{1,\chi_{n!}},\,2\hsparen{\#J}=\chi_{n!}+1}
 \max_{\mu\in J}U_{d,n!}^{\mu,x}\hsparen{\omega}}\ifnocf.
\end{equation}
\cfload[.]
Then there exist $\varrho\in\N\cap\hsclosedopen{2,\infty}$, $\mathfrak E,c\in\hsclosedopen{1,\infty}$
and a non-increasing $N\colon\hsopenclosed{0,1}\to\N$ such that
\begin{enumerate}[label=(\roman*)]
\item\llabel{index} it holds for all $\varepsilon\in\hsopenclosed{0,1}$ that
$N\hsparen{\varepsilon}=\min\hsset{m\in\N\cap\hsclosedopen{\varrho,\infty}\colon m!\ge\hsparen{\mathfrak E/\varepsilon}^{100/49}}$,
\item\llabel{error} it holds for all $d\in\N$, $\varepsilon\in\hsopenclosed{0,1}$, $x\in\R^d$ that
$\sum_{n=N\hsparen{\varepsilon}}^\infty
\hsparen{\E\hsbrackets{\hsabs{\mathbb{U}_{d,n}^x-u_d\hsparen{T,x}}^2}}^{1/2}\le\varepsilon$,
and
\item\llabel{work} for all $d\in\N$ there exist
$\mathcal T_{d,n}\in\hsset{\mathcal V\in\programspace\hsparen{\Omega,\mathfrak D_d,1}\colon\coord{\mathcal V}{3}\ge d}$, $n\in\N$, and
$\mathbf S_{d,n}\colon\R^d\times\Omega\to\mathsf{Trace}\backslash\hsset{\infty}$, $n\in\N$,
such that
\begin{enumerate}[label=(\alph*)]
\item\llabel{evaluation} for all $n,m\in\N$, $x\in\R^d$, $z\in\R^m$, $\omega\in\Omega$
with $m=\coord{\mathcal T_{d,n}}{3}$ and
$z=x\mathbin{\tupleconcat}\mathop{\tupleconcat}\nolimits_{j=1}^{m-d}\hsparen{0}$
there exists $\hsparen{\ell,p,v,\gamma,t}\in\registerrun\hsparen{\mathcal T_{d,n},z,\omega}$
with $\#\registerrun\hsparen{\mathcal T_{d,n},z,\omega}=1$ such that
$\hsparen[\big]{\operatorname{sel}_{m,1}\hsparen{v\hsparen{\ell},\coord{\mathcal T_{d,n}}{6}},
 \mathop{\tupleconcat}\nolimits_{j=1}^{\ell}\hsparen{\gamma\hsparen{j-1}}}
 =\hsparen{\hsparen{\mathbb{U}_{d,n}^x\hsparen{\omega}},\mathbf S_{d,n}\hsparen{x,\omega}}$
and
\begin{equation}\llabel{median-evaluation-count}
 \#\hsset{i\in\N_0\cap\hsclosedopen{0,\ell}\colon t\hsparen{i}\ne0}
 \le\work\hsparen{\mathbf S_{d,n}\hsparen{x,\omega}}
 =\#\hsset{i\in\N_0\cap\hsclosedopen{0,\ell}\colon\gamma\hsparen{i}=1}
\end{equation}
and
\item\llabel{cumulative-work} it holds for all $\varepsilon\in\hsopenclosed{0,1}$, $x\in\R^d$ that
$\sup_{\omega\in\Omega}\sum_{n=1}^{N\hsparen{\varepsilon}}
\work\hsparen{\mathbf S_{d,n}\hsparen{x,\omega}}\le cd^2\varepsilon^{-7}$.
\end{enumerate}
\end{enumerate}
\cfout
\end{athm}

\begin{aproof}
\begingroup\setlength{\rightskip}{0pt plus 2em}%
Throughout this proof let $\Lambda_1=L_1+2\mathfrak{r}L_2$,
$\Lambda_2=L_2+5\hsbrackets{2\mathfrak r}^{-1}\Lambda_1$,
$\Lambda_3=L_3+5L_2/\mathfrak{r}+12\Lambda_1\mathfrak{r}^{-2}$,
$\Lambda_4=\max\hsset{1,4L_1}$,
$\Lambda_5=\Lambda_1+\hsparen{1+2\mathfrak{R}}\Lambda_2$,
$\Lambda_6=\max\hsset{1,3\Lambda_5}$,
$\Lambda_7=2\Lambda_6$,
$\Lambda_8=2\Lambda_2+\hsparen{1+2\mathfrak{R}}\Lambda_3$,
$\Lambda_9=\max\hsset{1,2\pi^2\hsparen{\Lambda_7}^2/\mathrm e,36\pi^4\hsparen{\Lambda_7}^4T}$,
$\Lambda_{10}=2e^{\Lambda_9 T}\hsparen{\Lambda_4+\hsbrackets{\sqrt2\mathrm e \Lambda_9}^{-1}\pi \Lambda_7}$,
$\Lambda_{11}=6\hsparen{\Lambda_8\Lambda_{10}+\Lambda_6}$,
$\Lambda_{12}=\max\hsset{1,\Lambda_2\hsparen{\sqrt\pi T+\sqrt T}}$,
$\Lambda_{13}=\hsceil{\max\hsset{2,\hsparen{144\Lambda_{11}/\Lambda_6}^{20},\hsparen{51e^{9/4}}^{40},\hsparen{4\hsparen{\Lambda_{12}}^2}^{50}}}$,
for every $j\in\N$ let
$a_j=\hsbrackets{\Gamma\hsparen{1+j/2}}^{-1}\hsparen{\hsparen{j+1}!}^{49/100}\hsparen{\Lambda_{12}}^j$,
and for every $d,n\in\N$, $x\in\R^d$ let $V_{d,n}^x\colon\Omega\to\R$ satisfy for all $\omega\in\Omega$ that
\cfadd{set:cost:explicit.eq:cost:scheme:output}
\begin{equation}\llabel{eq:cost:auxiliary-median}
 V_{d,n}^x\hsparen{\omega}=\Pi\hsparen[\Bigg]{
 \min_{J\subseteq\N\cap\hsbrackets{1,\chi_n},\,2\hsparen{\#J}=\chi_n+1}
 \max_{\mu\in J}U_{d,n}^{\mu,x}\hsparen{\omega}}\ifnocf.
\end{equation}
\endgroup%
\cfload[.]
\startnewargseq
\argument{
 the fact that for all $j\in\N$ it holds that
 $a_j\Gamma\hsparen{1+j/2}=\hsparen{\hsparen{j+1}!}^{49/100}\hsparen{\Lambda_{12}}^j$;
 the fact that for all $j\in\N$ it holds that $\hsparen{1+1/j}^j\le e$, $j+3\le2\hsparen{j+2}$,
 and $\Gamma\hsparen{2+j/2}=\hsparen{1+j/2}\Gamma\hsparen{1+j/2}$;
}{that for all $j\in\N$ it holds that
\begin{equation}\llabel{threshold-ratios}
 \frac{\hsparen{51\hsparen{j+1}^{9/4}}^{j+1}}{\hsparen{51j^{9/4}}^j\hsparen{j+1}^{91/40}}
 =\frac{51\hsparen{j+1}^{9j/4}}{j^{9j/4}\hsparen{j+1}^{1/40}}
 \le\frac{51e^{9/4}}{\hsparen{j+1}^{1/40}}
\end{equation}
\begin{equation}\llabel{picard-ratio}
 \text{and}\qquad \frac{a_{j+2}}{a_j}
 =\frac{2\hsparen{\Lambda_{12}}^2\hsbrackets{\hsparen{j+2}\hsparen{j+3}}^{49/100}}{j+2}
 \le\frac{4\hsparen{\Lambda_{12}}^2}{\hsparen{j+2}^{1/50}}\dott
\end{equation}}
\argument{
 \cref{set:cost:explicit.eq:cost:scheme:allocations}; \lref{threshold-ratios};
 the fact that for all $n,j\in\N$ with $n\ge j!$ it holds that $\nu_n\ge j$ and $\nu_n!\le n$;
}{that
\begin{equation}\llabel{eq:explicit:cap-asymptotic}
 \lim_{j\to\infty}\frac{6\hsparen{51j^{9/4}}^j}{\hsparen{j!}^{91/40}}
 =\lim_{n\to\infty}\frac{6\hsparen{51\hsparen{\nu_n}^{9/4}}^{\nu_n}}{n^{91/40}}=0\dott
\end{equation}}
\argument{
 \lref{eq:explicit:cap-asymptotic};
 the fact that $\mathfrak R>0$ and $\lim_{j\to\infty}j!=\infty$;
}{that there exists $\varrho\in\N$ which satisfies that
\begin{equation}\llabel{factorial-threshold}
 \varrho=\min\hsset[\bigg]{j\in\N\cap\hsclosedopen{\Lambda_{13},\infty}\colon
 \hsparen{16\Lambda_{10}\le\mathfrak R\sqrt{j!}}\land
 \hsparen[\bigg]{8^{-15/8}\hsparen{j!}^{-3/64}+\frac{12\hsparen{51j^{9/4}}^j}{\hsparen{j!}^{91/40}}\le\frac18}}\dott
\end{equation}}
In the following let $\mathfrak C=\hsparen{256\hsparen{\Lambda_{10}}^2+3\mathfrak R^2}^{1/2}+e^{\Lambda_2 T}\hsparen{L_1+T\Lambda_2}
+\mathfrak R\max\hsset{a_{\varrho},a_{\varrho+1}}$,
for every $d,a,b\in\N$, $A\in\mathcal P\hsparen{\R^a}\backslash\hsset{\varnothing}$, $B\in\hsclosedopen{0,\infty}^{A\times\Omega}$
let $\mathscr P_{d,a,b}\hsparen{A,B}\subseteq\hsparen{\R^b}^{A\times\Omega}$ satisfy
\begin{equation}\llabel{admissible-evaluations}
\begin{aligned}
 &\mathscr P_{d,a,b}\hsparen{A,B}\\
 &\quad=\bigcup_{m=a}^\infty\bigcup_{\mathcal V\in\programspace\hsparen{\Omega,\mathfrak D_d,b},\,\coord{\mathcal V}{3}=m}
 \bigcap_{x\in A,\,\omega\in\Omega}
 \bigcap_{z\in\R^m,\,z=x\mathbin{\tupleconcat}\mathop{\tupleconcat}\nolimits_{i=1}^{m-a}\hsparen{0}}
 \bigcup_{\hsparen{\ell,p,v,\gamma,t}\in\registerrun\hsparen{\mathcal V,z,\omega}}\\
 &\qquad\hsset[\Bigg]{g\in\hsparen{\R^b}^{A\times\Omega}\colon
 \hsbrackets[\Bigg]{\begin{aligned}
 &\hsparen{\#\registerrun\hsparen{\mathcal V,z,\omega}=1}
 \land\hsparen{g\hsparen{x,\omega}=\operatorname{sel}_{m,b}\hsparen{v\hsparen{\ell},\coord{\mathcal V}{6}}}\\
 &\land\hsparen[\Big]{\work\hsparen[\Big]{\mathop{\tupleconcat}\nolimits_{i=1}^\ell\hsparen{\gamma\hsparen{i-1}}}\le B\hsparen{x,\omega}}
 \end{aligned}}},
\end{aligned}
\end{equation}
for every $d,a,b\in\N$, $c\in\hsclosedopen{0,\infty}$ let
$\mathscr Q_{d,a,b}\hsparen{c}=\mathscr P_{d,a,b}\hsparen{\R^a,\hsparen{\R^a\times\Omega\ni\hsparen{x,\omega}\mapsto c\in\hsclosedopen{0,\infty}}}$,
for every $h\in\N$ let $\mathcal O_h\colon\R^h\to\R^h$
satisfy for all $y=\hsparen{y_1,\ldots,y_h}\in\R^h$, $k\in\N\cap\hsbrackets{1,h}$ that
\begin{equation}\llabel{order-statistics}
 \coord{\mathcal O_h\hsparen{y}}{k}=
 \min_{J\subseteq\N\cap\hsbrackets{1,h},\,\#J=k}\max_{i\in J}y_i,
\end{equation}
and for every $h,i\in\N$ with $i<h$ let $\rho_{h,i}\colon\R^h\to\R^h$
satisfy for all $y=\hsparen{y_1,\ldots,y_h}\in\R^h$, $k\in\N\cap\hsbrackets{1,h}$ that
\begin{equation}\llabel{compare-entries}
 \coord{\rho_{h,i}\hsparen{y}}{k}=
 \begin{cases}
 \min\hsset{y_i,y_{i+1}}&\colon k=i\\
 \max\hsset{y_i,y_{i+1}}&\colon k=i+1\\
 y_k&\colon k\notin\hsset{i,i+1}\ifnocf.
 \end{cases}
\end{equation}
\cfload[.]
\startnewargseq
\argument{
 \cref{set:cost:work.work-trace}; \cref{set:cost:work.work-sequence};
 the fact that for all $m\in\N$, $s=\hsparen{s_1,\ldots,s_m}\in\hsset{0,1}^m$ it holds that
 $\sum_{j=1}^m s_j=\#\hsset{j\in\N\cap\hsbrackets{1,m}\colon s_j=1}$;
}{that for all $m\in\N$, $s=\hsparen{s_1,\ldots,s_m}\in\hsset{0,1}^m$, $t\in\mathsf{Trace}$ it holds that
\begin{equation}\llabel{unit-trace}
 \work\hsparen{\varnothing}=0
 \qquad\text{and}\qquad
 \work\hsparen{s\diamond t}=\#\hsset{j\in\N\cap\hsbrackets{1,m}\colon s_j=1}+\work\hsparen{t}\dott
\end{equation}}
\argument{
 \cref{def:cost:register.register-transition}; \cref{def:cost:register.register-input-runs};
 \cref{set:cost:work.work-trace}; \lref{unit-trace};
 the fact that for all $d\in\N$, $i\in\mathcal I$, $\omega\in\Omega$, $y\in D_{\hsparen{d,i}}$ it holds that
 $\coord{\coord{\mathfrak D_d}{i}}{5}\hsparen{\omega,y}=1$;
}{that for all $d,b\in\N$, $\mathcal V\in\programspace\hsparen{\Omega,\mathfrak D_d,b}$,
 $z\in\R^{\coord{\mathcal V}{3}}$, $\omega\in\Omega$, $\hsparen{\ell,p,v,\gamma,t}\in\registerrun\hsparen{\mathcal V,z,\omega}$,
 $j\in\N_0\cap\hsclosedopen{0,\ell}$ it holds that
 $\gamma\hsparen{j}\in\hsset{0,1}$, $\mathbf1_{\hsset{1}\times\mathcal I}\hsparen{t\hsparen{j}}\le\gamma\hsparen{j}$, and
\begin{equation}\llabel{oracle-tag-count}
 \#\hsset{a\in\N_0\cap\hsclosedopen{0,\ell}\colon t\hsparen{a}\ne0}
 \le\sum_{a=0}^{\ell-1}\gamma\hsparen{a}
 =\#\hsset{a\in\N_0\cap\hsclosedopen{0,\ell}\colon\gamma\hsparen{a}=1}\dott
\end{equation}}
We claim that for all $d,n,\mu\in\N$, $x\in\R^d$, $J\in\mathcal B\hsparen{\R}$ it holds that
\begin{equation}\llabel{block-output-measurability}
 \hsparen{U_{d,n}^{\mu,x}}^{-1}\hsparen{J}
 =\hsset{\omega\in\Omega\colon U_{d,n}^{\mu,x}\hsparen{\omega}\in J}\in\mathcal F
\end{equation}
and that for all $d,n,\mu\in\N$, $m\in\N\cap\hsclosedopen{\varrho!,\infty}$ it holds that
\begin{equation}\llabel{block-evaluation-claim}
 \hsparen{\R^d\times\Omega\ni\hsparen{x,\omega}\mapsto\hsparen{U_{d,n}^{\mu,x}\hsparen{\omega}}\in\R^1}
 \in\mathscr Q_{d,d,1}\hsparen{10^4\hsparen{d+1}^2\hsparen{\hsceil{n^{17/5}}+1}}
\end{equation}
\begin{equation}\llabel{eq:explicit:finite-error}
 \text{and}\qquad
 \sup_{x\in\R^d}\LpNorm{V_{d,m}^x-u_d\hsparen{T,x}}_{L^2\hsparen{\Prob;\R}}\le\mathfrak C m^{-49/100}.
\end{equation}
In the following let $d,n\in\N$,
for every $i\in\N$, $\vartheta\in\Theta$ let $\mathbf L_i^\vartheta\colon\Omega\to\N_0$
satisfy for all $\omega\in\Omega$, $A\in\mathcal P\hsparen{\N_0}$ with
$A=\hsset{a\in\N_0\colon 64\nu_n R^{\hsparen{i,a}\mathbin{\tupleconcat}\vartheta}\hsparen{\omega}>32\nu_n-1}$ that
\begin{equation}\llabel{ideal-levels}
 \mathbf L_i^\vartheta\hsparen{\omega}=
 \begin{cases}
 \min A&\colon A\ne\varnothing\\
 \hsceil{n^{17/5}}+1&\colon A=\varnothing,
 \end{cases}
\end{equation}
let $\mathbf W_j^\vartheta\colon\Omega\to\N_0$, $\hsparen{j,\vartheta}\in\N_0\times\Theta$,
$\mathbf P_{j,\ell}^\vartheta\colon\R^{d+1}\times\Omega\to\R^{2d+1}$,
$\hsparen{j,\ell,\vartheta}\in\N\times\hsparen{\N_0\cup\hsset{-1}}\times\Theta$,
and $\mathbf B_j^{\vartheta,k}\colon\R^{2d+1}\times\Omega\to\R^{d+\min\hsset{1,\hsabs{k}}}$,
$\hsparen{j,\vartheta,k}\in\N_0\times\Theta\times\hsset{-1,0,1,2}$,
satisfy for all $j\in\N$, $\ell\in\N_0$, $\vartheta\in\Theta$, $k\in\hsset{0,1}$,
$\tau\in\R$, $x,y\in\R^d$ that
\begin{equation}\llabel{ideal-initial-values}
 \mathbf W_0^\vartheta=0,\qquad
 \mathbf P_{j,-1}^\vartheta=0,\qquad
 \mathbf B_0^{\vartheta,-k}=0,\qquad
 \mathbf B_0^{\vartheta,1+k}=0,
\end{equation}
\begin{equation}\llabel{auxiliary-level-estimates}
 \textstyle \mathbf P_{j,\ell}^{\vartheta}\hsparen{\tau,x}=
 \frac1{2^\ell}\sum_{i=1}^{2^\ell}\mathcal H_{d,n}^{\vartheta\mathbin{\tupleconcat}\hsparen{0,i}}
 \hsparen[\Big]{\frac1{2^\ell}\sum_{a=1}^{2^\ell}
 \mathbf B_{j-1}^{\vartheta\mathbin{\tupleconcat}\hsparen{1,a},1}\hsparen{\tau,x,0}},
\end{equation}
\begin{equation}\llabel{ideal-coefficients}
 \begin{aligned}
 &\hsparen{\mathbf B_j^{\vartheta,0}\hsparen{\tau,x,y},\mathbf B_j^{\vartheta,-1}\hsparen{\tau,x,y}}\\
 &\quad=\frac{64\nu_n}{\hsparen{32\nu_n+1}\hsceil{\hsparen{\nu_n}^{5/4}}}
 \sum_{i=1}^{\hsceil{\hsparen{\nu_n}^{5/4}}}
 \hsparen[\Bigg]{\frac{64\nu_n}{32\nu_n-1}}^{\mathbf L_i^{\vartheta\mathbin{\tupleconcat}\hsparen{1}}}
 \sum_{z=0}^1\hsparen{-1}^z
 \mathbf P_{j,\mathbf L_i^{\vartheta\mathbin{\tupleconcat}\hsparen{1}}-z}^{\vartheta\mathbin{\tupleconcat}\hsparen{1,2+z,i}}\hsparen{X_d^\vartheta\hsparen{\tau,x}},
 \end{aligned}
\end{equation}
\begin{equation}\llabel{ideal-state}
 \begin{aligned}
 &\hsparen{\sqrt2}^k\mathbf B_j^{\vartheta,1+k}\hsparen{\tau,x,y}
 =\hsparen{\hsinner{y,\xi_d^{\hsparen{0}\mathbin{\tupleconcat}\vartheta}}}^k
 \mathcal A_{d,n}^{\vartheta\mathbin{\tupleconcat}\hsparen{0}}\hsparen{x+\sqrt2\tau\xi_d^{\hsparen{0}\mathbin{\tupleconcat}\vartheta}}\\
 &\quad+\pi\tau\hsparen{\beta^\vartheta}^{1-k}\hsparen{\hsinner{y,\xi_d^{\hsparen{1}\mathbin{\tupleconcat}\vartheta}}}^k
 \hsbrackets[\Big]{\tau\alpha^\vartheta\mathbf B_j^{\vartheta,-1}\hsparen{\tau,x,0}
 +\mathbf B_{j-1}^{\vartheta\mathbin{\tupleconcat}\hsparen{2},2}\hsparen{X_d^\vartheta\hsparen{\tau,x},\mathbf B_j^{\vartheta,0}\hsparen{\tau,x,0}}},
 \end{aligned}
\end{equation}
and
\begin{equation}\llabel{ideal-charge}
 \textstyle\mathbf W_j^\vartheta=1+\mathbf W_{j-1}^{\vartheta\mathbin{\tupleconcat}\hsparen{2}}+
 \sum_{i=1}^{\hsceil{\hsparen{\nu_n}^{5/4}}}
 \hsbrackets[\bigg]{2^{3+\mathbf L_i^{\vartheta\mathbin{\tupleconcat}\hsparen{1}}}+
 \sum_{s=2}^3\sum_{a=1}^{\hsfloor[\big]{2^{\mathbf L_i^{\vartheta\mathbin{\tupleconcat}\hsparen{1}}+2-s}}}
 \mathbf W_{j-1}^{\vartheta\mathbin{\tupleconcat}\hsparen{1,s,i,1,a}}},
\end{equation}
for every $j\in\N_0$, $\vartheta\in\Theta$ let
$\mathbf{B}_j^{\vartheta}\colon\R^{2d+1}\times\Omega\to\R^{d+1}$ and
$\mathbf{C}_j^{\vartheta}\colon\R^{d+1}\times\Omega\to\R^{2d+1}$ satisfy for all $\tau\in\R$, $x,y\in\R^d$ that
\begin{equation}\llabel{ideal-fields}
 \mathbf B_j^\vartheta\hsparen{\tau,x,y}=\mathbf B_j^{\vartheta,1}\hsparen{\tau,x,y}
 \qquad\text{and}\qquad
 \mathbf C_j^\vartheta\hsparen{\tau,x}
 =\hsparen{\mathbf B_j^{\vartheta,0}\hsparen{\tau,x,0},\mathbf B_j^{\vartheta,-1}\hsparen{\tau,x,0}},
\end{equation}
for every $\mu\in\N$ let $E_\mu\subseteq\Omega$ satisfy
\begin{equation}\llabel{block-abort}
 E_\mu=\hsset[\Bigg]{\omega\in\Omega\colon
 \sum_{i=1}^{\hsceil{n^{9/8}}}\mathbf W_{\nu_n}^{\hsparen{\mu,i}}\hsparen{\omega}>\hsceil{n^{17/5}}}
\end{equation}
and for every $x\in\R^d$ let $\mathscr S_\mu^x\colon\Omega\to\R$ satisfy
\begin{equation}\llabel{ideal-block}
 \mathscr S_\mu^x=\frac{1}{\hsceil{n^{9/8}}}\sum_{i=1}^{\hsceil{n^{9/8}}}
 \coord{\mathbf B_{\nu_n}^{\hsparen{\mu,i}}\hsparen{\sqrt T,x,0}}{1},
\end{equation}
let $Q\colon\R^{d+1}\to\R^{d+1}$ satisfy for all $v\in\R^{d+1}$ that
\begin{equation}
\llabel{eq:explicit:radial-extension}
 Q\hsparen{v}=
 \begin{cases}
 0&\colon v=0\\
 v\min\hsset[\bigg]{1,\frac{2\mathfrak{r}}{\hsabs{v}}}&\colon v\ne0,
 \end{cases}
\end{equation}
let $\mathbf g\colon\R^d\to\R$ and
$\mathbf f=\hsparen{\mathbf f\hsparen{w_1,w_2}}_{\hsparen{w_1,w_2}\in\R\times\R^d}\colon\R^{d+1}\to\R$
satisfy for all $x\in\R^d$, $z\in\R^{d+1}$ that
\begin{equation}\llabel{gaussian-averages}
 \mathbf g\hsparen{x}=\E\hsbrackets[\Bigg]{u_d\hsparen[\bigg]{0,x+\frac{\xi_d^{\hsparen{5}}}{n\hsparen{d+1}}}}
 \qquad\text{and}\qquad
 \mathbf f\hsparen{z}=\E\hsbrackets[\Bigg]{f_d\hsparen[\bigg]{z+\frac{\xi_{d+1}^{\hsparen{5}}}{n\hsparen{d+1}}}},
\end{equation}
let $v_j=\hsparen{v_j\hsparen{t,x}}_{\hsparen{t,x}\in\hsbrackets{0,T}\times\R^d}
\in C\hsparen{\hsbrackets{0,T}\times\R^d,\R}$, $j\in\N_0$,
satisfy for all $j\in\N_0$, $s\in\hsbrackets{0,T}$, $y\in\R^d$ that
$v_0=0$, $v_j\hsparen{s,\cdot}\in C^1\hsparen{\R^d,\R}$, and
\begin{equation}\llabel{scalar-picard}
 v_{j+1}\hsparen{s,y}=\hsparen{\heatP_s\mathbf g}\hsparen{y}
 +\heatJ_{\mathbf f\hsparen{v_j,\grad[x]{v_j}}}\hsparen{s,y},
\end{equation}
and let $H\colon\R^{d+1}\to\R^d\times\R^{d+1}$ satisfy for all $z\in\R^{d+1}$,
$w=\hsparen{w_1,w_2}\in\R\times\R^d$ with $w=\psi_d\hsparen{z}$ that
\begin{equation}\llabel{mean-coefficient}
 H\hsparen{z}=\hsparen[\big]{\hsparen{\grad[w_2]{\mathbf f}}\hsparen{w},
 \mathbf f\hsparen{w}-\hsinner{\hsparen{\grad[w_2]{\mathbf f}}\hsparen{w},w_2},
 \hsparen{\partial_{w_1}\mathbf f}\hsparen{w}w_2}\ifnocf.
\end{equation}
\cfload[.]
\startnewargseq
\argument{
 \cref{set:cost:explicit.seed-marginals};
 the assumption that $\xi_m^\vartheta$, $\hsparen{m,\vartheta}\in\N\times\Theta$, are independent;
 the assumption that $R^\vartheta$, $\vartheta\in\Theta$, are independent;
 the assumption that $\hsparen{\xi_m^\vartheta}_{\hsparen{m,\vartheta}\in\N\times\Theta}$ and
 $\hsparen{R^\vartheta}_{\vartheta\in\Theta}$ are independent;
}{that for all $I\in\mathcal P\hsparen{\N\times\Theta}$, $J\in\mathcal P\hsparen{\Theta}$,
 $\hsparen{E_{m,\vartheta}}_{\hsparen{m,\vartheta}\in I}\in\prod_{\hsparen{m,\vartheta}\in I}\mathcal B\hsparen{\R^m}$,
 $\hsparen{D_\vartheta}_{\vartheta\in J}\in\prod_{\vartheta\in J}\mathcal B\hsparen{\hsparen{0,1}}$
 with $(\#I)+(\#J)<\infty$ it holds that
\begin{equation}\llabel{seed-product-law}
 \Prob\hsparen[\Bigg]{\bigcap_{\hsparen{m,\vartheta}\in I}\hsparen{\xi_m^\vartheta}^{-1}\hsparen{E_{m,\vartheta}}
 \cap\bigcap_{\vartheta\in J}\hsparen{R^\vartheta}^{-1}\hsparen{D_\vartheta}}
 =\hsparen[\Bigg]{\prod_{\hsparen{m,\vartheta}\in I}
 \int_{E_{m,\vartheta}}\frac{e^{-\hsabs{z}^2/2}}{\hsparen{2\pi}^{m/2}}\dd z}
 \hsparen[\Bigg]{\prod_{\vartheta\in J}\int_{D_\vartheta}\dd r}\dott
\end{equation}}
\argument{
 \lref{seed-product-law};
 the fact that $0<\hsbrackets{64\nu_n}^{-1}\hsparen{32\nu_n-1}<1$;
 continuity of probability from above;
}{that for all $i\in\N$, $\vartheta\in\Theta$ it holds that
\begin{equation}\llabel{infinite-level-search}
 \Prob\hsparen[\Bigg]{\bigcap_{a=0}^\infty
 \hsset{\omega\in\Omega\colon64\nu_n R^{\hsparen{i,a}\mathbin{\tupleconcat}\vartheta}\hsparen{\omega}\le32\nu_n-1}}
 =\lim_{k\to\infty}\hsparen[\bigg]{\frac{32\nu_n-1}{64\nu_n}}^k=0\dott
\end{equation}}
\argument{
 \cref{set:cost:explicit.eq:cost:scheme:time};
 \lref{ideal-levels}; \lref{seed-product-law}; \lref{infinite-level-search};
}{that for all $i\in\N$, $\vartheta\in\Theta$, $\ell\in\N_0$ it holds that
\begin{equation}\llabel{ideal-law}
 \Psi_{n,i}^\vartheta=\min\hsset{\mathbf L_i^\vartheta,\hsceil{n^{17/5}}+1}
 \qquad\text{and}\qquad
 \Prob\hsparen{\mathbf L_i^\vartheta=\ell}
 =\frac{\hsparen{32\nu_n+1}\hsparen{32\nu_n-1}^\ell}{\hsparen{64\nu_n}^{\ell+1}}\dott
\end{equation}}
We claim that for all $j\in\N_0$, $\theta\in\Theta$, $k\in\hsset{1,2}$, $\tau\in\R$, $x,y\in\R^d$ it holds that
$\mathsf W_{n,j}^\theta=\min\hsset{\mathbf W_j^\theta,\hsceil{n^{17/5}}+1}$ and
\begin{equation}\llabel{stopped-states}
 \mathbf1_{\hsbrackets{0,\hsceil{n^{17/5}}}}\hsparen{\mathbf W_j^\theta}\mathsf B_{d,n,j}^{\theta,k}\hsparen{\tau,x,y}
 =\mathbf1_{\hsbrackets{0,\hsceil{n^{17/5}}}}\hsparen{\mathbf W_j^\theta}\mathbf B_j^{\theta,k}\hsparen{\tau,x,y}.
\end{equation}
We now prove \lref{stopped-states} by induction on $j\in\N_0$.
For the base case $j=0$:
\startnewargseq
\argument{
 \cref{set:cost:explicit.eq:cost:scheme:empirical-coefficients};
 \cref{set:cost:explicit.eq:cost:scheme:charge-recursion};
 \lref{ideal-initial-values};
}{that for all $\theta\in\Theta$, $k\in\hsset{1,2}$ it holds that
\begin{equation}\llabel{stopped-base}
 \mathsf W_{n,0}^\theta=\mathbf W_0^\theta=0
 \qquad\text{and}\qquad
 \mathsf B_{d,n,0}^{\theta,k}=\mathbf B_0^{\theta,k}=0\dott
\end{equation}}
This proves \lref{stopped-states} in the base case $j=0$.
For the induction step we assume that there exists $\ell\in\N_0$ which satisfies for all
$\theta\in\Theta$, $k\in\hsset{1,2}$, $\tau\in\R$, $x,y\in\R^d$ that
$\mathsf W_{n,\ell}^\theta=\min\hsset{\mathbf W_\ell^\theta,\hsceil{n^{17/5}}+1}$ and
\begin{equation}\llabel{stopped-hypothesis}
 \mathbf1_{\hsbrackets{0,\hsceil{n^{17/5}}}}\hsparen{\mathbf W_\ell^\theta}\mathsf B_{d,n,\ell}^{\theta,k}\hsparen{\tau,x,y}
 =\mathbf1_{\hsbrackets{0,\hsceil{n^{17/5}}}}\hsparen{\mathbf W_\ell^\theta}\mathbf B_\ell^{\theta,k}\hsparen{\tau,x,y}.
\end{equation}
\startnewargseq
\argument{
 \cref{set:cost:explicit.eq:cost:scheme:charge-recursion};
 \lref{ideal-charge}; \lref{ideal-law}; \lref{stopped-hypothesis};
 the fact that for all $a\in\N_0$ it holds that $2^{3+a}>a$;
}{that for all $\theta\in\Theta$ it holds that
\begin{equation}\llabel{stopped-charge-step}
 \mathsf W_{n,\ell+1}^\theta=1+\min\hsset{\hsceil{n^{17/5}},\mathbf W_{\ell+1}^\theta-1}
 =\min\hsset{\mathbf W_{\ell+1}^\theta,\hsceil{n^{17/5}}+1}\dott
\end{equation}}
\argument{
 \lref{ideal-charge}; \lref{ideal-law};
}{that for all $\theta\in\Theta$, $\omega\in\Omega$, $i\in\N\cap\hsbrackets{1,\hsceil{\hsparen{\nu_n}^{5/4}}}$, $s\in\hsset{2,3}$, $h\in\N_0$,
 $a\in\N$ with $a\le 2^{h+2-s}$, $\mathbf W_{\ell+1}^\theta\hsparen{\omega}\le \hsceil{n^{17/5}}$,
 and $h=\mathbf L_i^{\theta\mathbin{\tupleconcat}\hsparen{1}}\hsparen{\omega}$ it holds that
\begin{equation}\llabel{accepted-children}
 \Psi_{n,i}^{\theta\mathbin{\tupleconcat}\hsparen{1}}\hsparen{\omega}=h
 \qquad\text{and}\qquad
 \max\hsset{2^{3+h},\mathbf W_\ell^{\theta\mathbin{\tupleconcat}\hsparen{2}}\hsparen{\omega},
 \mathbf W_\ell^{\theta\mathbin{\tupleconcat}\hsparen{1,s,i,1,a}}\hsparen{\omega}}<\hsceil{n^{17/5}}\dott
\end{equation}}
\argument{
 \cref{set:cost:explicit.eq:cost:scheme:empirical-coefficients};
 \cref{set:cost:explicit.eq:cost:scheme:coefficients}; \cref{set:cost:explicit.eq:cost:scheme:state-recursion};
 \lref{ideal-initial-values}; \lref{auxiliary-level-estimates}; \lref{ideal-coefficients}; \lref{ideal-state};
 \lref{stopped-hypothesis}; \lref{accepted-children};
}{that for all $\theta\in\Theta$, $k\in\hsset{-1,0,1,2}$, $\tau\in\R$, $x,y\in\R^d$ it holds that
\begin{equation}\llabel{stopped-state-step}
 \mathbf1_{\hsbrackets{0,\hsceil{n^{17/5}}}}\hsparen{\mathbf W_{\ell+1}^\theta}\mathsf B_{d,n,\ell+1}^{\theta,k}\hsparen{\tau,x,y}
 =\mathbf1_{\hsbrackets{0,\hsceil{n^{17/5}}}}\hsparen{\mathbf W_{\ell+1}^\theta}\mathbf B_{\ell+1}^{\theta,k}\hsparen{\tau,x,y}\dott
\end{equation}}
\argument{
 \lref{stopped-base}; \lref{stopped-charge-step}; \lref{stopped-state-step}; induction;
}{\lref{stopped-states}\dott}
\argument{
 \cref{set:cost:explicit.eq:cost:scheme:output};
 \lref{ideal-fields}; \lref{block-abort}; \lref{ideal-block}; \lref{stopped-states};
 the fact that for all $m\in\N$, $r\in\N_0$, $z=\hsparen{z_1,\ldots,z_m}\in\hsparen{\N_0}^m$ it holds that
 $\hsparen{\sum_{i=1}^m\min\hsset{z_i,r+1}\le r}\Leftrightarrow\hsparen{\sum_{i=1}^m z_i\le r}$;
}{that for all $\mu\in\N$, $x\in\R^d$ it holds that
\begin{equation}\llabel{stopped-ideal-output}
 U_{d,n}^{\mu,x}=\mathscr S_\mu^x\mathbf1_{\Omega\backslash E_\mu}\dott
\end{equation}}
In the following for every $\theta\in\Theta$ let
$\mathfrak I_\theta=\hsset{\eta\in\Theta\colon\exists\,\gamma\in\Theta\cup\hsset{\varnothing}\colon\eta=\theta\mathbin{\tupleconcat}\gamma}$
and
\begin{equation}\llabel{root-seeds}
 \mathscr F_\theta=\sigma\hsparen[\Big]{R^{\hsparen{i,a}\mathbin{\tupleconcat}\eta},
 \xi_m^{\hsparen{b}\mathbin{\tupleconcat}\eta},\xi_m^{\hsparen{c,i}\mathbin{\tupleconcat}\eta}\colon
 i,m\in\N,a\in\N_0,b\in\hsset{0,1,4},c\in\hsset{2,3},\eta\in\mathfrak I_\theta}\ifnocf.
\end{equation}
\cfload[.]
\startnewargseq
\argument{
 \lref{seed-product-law}; \lref{root-seeds};
 the fact that for all $k\in\N$, $\theta,\eta\in\hsparen{\N_0}^k$ with $\theta\ne\eta$ it holds that
 $\mathfrak I_\theta\cap\mathfrak I_\eta=\varnothing$;
 Dynkin's $\pi$-$\lambda$ theorem;
}{that for all $k\in\N$, $J\in\mathcal P\hsparen{\hsparen{\N_0}^k}$,
 $\hsparen{A_\theta}_{\theta\in J}\in\prod_{\theta\in J}\mathscr F_\theta$ with $\#J<\infty$ it holds that
\begin{equation}\llabel{root-independence}
 \Prob\hsparen[\big]{\cap_{\theta\in J}A_\theta}=\prod_{\theta\in J}\Prob\hsparen{A_\theta}\dott
\end{equation}}
\argument{
 \cref{set:cost:explicit.eq:cost:scheme:angles}; \lref{seed-product-law}; \lref{root-seeds};
 the assumption that for all $\theta\in\Theta$, $\tau\in\R$, $x\in\R^d$ it holds that
 $X_d^\theta\hsparen{\tau,x}=\hsparen{\tau\alpha^\theta,x+\sqrt2\tau\beta^\theta\xi_d^{\hsparen{1}\mathbin{\tupleconcat}\theta}}$;
 the fact that for all $a\in\R$ it holds that $\mathcal N\hsparen{0,1}\hsparen{\hsset{-a,a}}=0$;
 Fubini's theorem;
}{that for all $\theta\in\Theta$, $\tau\in\R$, $x\in\R^d$, $D\in\mathcal B\hsparen{\R^{d+1}}$ it holds that
$X_d^\theta\hsparen{\tau,x}=\hsparen{\tau\alpha^\theta,x+\sqrt2\tau\beta^\theta\xi_d^{\hsparen{1}\mathbin{\tupleconcat}\theta}}$,
$\Prob\hsparen{0<\alpha^\theta\le1}=1$, and
\begin{equation}\llabel{position-measurability}
 \hsparen{X_d^\theta}^{-1}\hsparen{D}\in\mathcal B\hsparen{\R^{d+1}}\otimes\mathscr F_\theta\dott
\end{equation}}
We claim that for all $j\in\N_0$, $\theta\in\Theta$, $k\in\hsset{-1,0,1,2}$,
$A\in\mathcal P\hsparen{\N_0}$, $D\in\mathcal B\hsparen{\R^{d+\min\hsset{1,\hsabs{k}}}}$ it holds that
\begin{equation}\llabel{state-measurability}
 \hsparen{\mathbf W_j^\theta}^{-1}\hsparen{A}\in\mathscr F_\theta
 \qquad\text{and}\qquad
 \hsparen{\mathbf B_j^{\theta,k}}^{-1}\hsparen{D}\in\mathcal B\hsparen{\R^{2d+1}}\otimes\mathscr F_\theta.
\end{equation}
We now prove \lref{state-measurability} by induction on $j\in\N_0$.
For the base case $j=0$:
\startnewargseq
\argument{
 \lref{ideal-initial-values};
}{that for all $\theta\in\Theta$, $k\in\hsset{-1,0,1,2}$, $A\in\mathcal P\hsparen{\N_0}$,
$D\in\mathcal B\hsparen{\R^{d+\min\hsset{1,\hsabs{k}}}}$ it holds that
\begin{equation}\llabel{state-measurability-base}
 \hsparen{\mathbf W_0^\theta}^{-1}\hsparen{A}\in\hsset{\varnothing,\Omega}
 \qquad\text{and}\qquad
 \hsparen{\mathbf B_0^{\theta,k}}^{-1}\hsparen{D}\in\hsset{\varnothing,\R^{2d+1}\times\Omega}\dott
\end{equation}}
This proves \lref{state-measurability} in the base case $j=0$.
For the induction step we assume that there exists $\ell\in\N_0$ which satisfies for all
$\theta\in\Theta$, $k\in\hsset{-1,0,1,2}$, $A\in\mathcal P\hsparen{\N_0}$,
$D\in\mathcal B\hsparen{\R^{d+\min\hsset{1,\hsabs{k}}}}$ that
\begin{equation}\llabel{state-measurability-hypothesis}
 \hsparen{\mathbf W_\ell^\theta}^{-1}\hsparen{A}\in\mathscr F_\theta
 \qquad\text{and}\qquad
 \hsparen{\mathbf B_\ell^{\theta,k}}^{-1}\hsparen{D}\in\mathcal B\hsparen{\R^{2d+1}}\otimes\mathscr F_\theta.
\end{equation}
\startnewargseq
\argument{
 \cref{set:cost:explicit.eq:cost:scheme:observation}; \cref{set:cost:explicit.eq:cost:scheme:paired-observation};
 \cref{set:cost:explicit.eq:cost:scheme:observations}; \cref{set:cost:explicit.eq:cost:scheme:coefficient-map};
 \cref{set:cost:explicit.eq:cost:scheme:angles};
 \lref{ideal-levels}; \lref{ideal-initial-values}; \lref{auxiliary-level-estimates}; \lref{root-seeds};
 \lref{state-measurability-hypothesis};
 the fact that for all $\theta\in\Theta$, $\eta\in\mathfrak I_\theta$ it holds that $\mathscr F_\eta\subseteq\mathscr F_\theta$;
 the fact that $u_d$, $f_d$, and $\psi_d$ are continuous;
}{that for all $\theta\in\Theta$, $i\in\N$, $h\in\N_0$, $D\in\mathcal B\hsparen{\R^{2d+1}}$ it holds that
\begin{equation}\llabel{state-level-measurability}
 \hsparen{\mathbf L_i^\theta}^{-1}\hsparen{\hsset{h}}\in\mathscr F_\theta
 \qquad\text{and}\qquad
 \hsparen{\mathbf P_{\ell+1,h}^\theta}^{-1}\hsparen{D}\in\mathcal B\hsparen{\R^{d+1}}\otimes\mathscr F_\theta\dott
\end{equation}}
\argument{
 \cref{set:cost:explicit.eq:cost:scheme:observation}; \cref{set:cost:explicit.eq:cost:scheme:observations};
 \cref{set:cost:explicit.eq:cost:scheme:angles};
 \lref{ideal-initial-values}; \lref{ideal-coefficients}; \lref{ideal-state}; \lref{ideal-charge}; \lref{root-seeds};
 \lref{position-measurability}; \lref{state-measurability-hypothesis}; \lref{state-level-measurability};
 the fact that for all $\theta\in\Theta$, $\eta\in\mathfrak I_\theta$ it holds that $\mathscr F_\eta\subseteq\mathscr F_\theta$;
 the fact that for all $\theta\in\Theta$, $i\in\N$ it holds that
 $\Omega=\bigcup_{h=0}^\infty\hsparen{\mathbf L_i^\theta}^{-1}\hsparen{\hsset{h}}$;
}{that for all $\theta\in\Theta$, $k\in\hsset{-1,0,1,2}$, $A\in\mathcal P\hsparen{\N_0}$,
$D\in\mathcal B\hsparen{\R^{d+\min\hsset{1,\hsabs{k}}}}$ it holds that
\begin{equation}\llabel{state-measurability-step}
 \hsparen{\mathbf W_{\ell+1}^\theta}^{-1}\hsparen{A}\in\mathscr F_\theta
 \qquad\text{and}\qquad
 \hsparen{\mathbf B_{\ell+1}^{\theta,k}}^{-1}\hsparen{D}\in\mathcal B\hsparen{\R^{2d+1}}\otimes\mathscr F_\theta\dott
\end{equation}}
\argument{
 \lref{state-measurability-base}; \lref{state-measurability-step}; induction;
}{\lref{state-measurability}\dott}

\startnewargseq
\argument{
 \lref{ideal-fields}; \lref{block-abort}; \lref{ideal-block}; \lref{stopped-ideal-output}; \lref{root-seeds}; \lref{state-measurability};
 the fact that for all $\mu,i\in\N$ it holds that $\mathscr F_{\hsparen{\mu,i}}\subseteq\mathscr F_{\hsparen{\mu}}$;
}{that for all $\mu\in\N$, $x\in\R^d$, $J\in\mathcal B\hsparen{\R}$ it holds that
\begin{equation}\llabel{block-measurability}
 E_\mu\in\mathscr F_{\hsparen{\mu}},\qquad
 \hsparen{\mathscr S_\mu^x}^{-1}\hsparen{J}\in\mathscr F_{\hsparen{\mu}},
 \qquad\text{and}\qquad
 \hsparen{U_{d,n}^{\mu,x}}^{-1}\hsparen{J}\in\mathscr F_{\hsparen{\mu}}\dott
\end{equation}}
\argument{
 \cref{set:cost:explicit.eq:cost:scheme:lipschitz};
 \lref{eq:explicit:radial-extension};
 the projection theorem for closed convex sets;
}{that
\begin{equation}\llabel{eq:explicit:extension-bounds}
 \supnorm{Q}_\infty\le2\mathfrak r,\qquad \lipconstant\hsparen{Q}\le1,\qquad
 \hsparen{F_d\circ Q}\hsparen{0}=F_d\hsparen{0},
 \qquad\text{and}\qquad \lipconstant\hsparen{F_d\circ Q}\le L_2\dott
\end{equation}}
\argument{
 \cref{set:cost:explicit.eq:cost:scheme:data}; \lref{eq:explicit:extension-bounds};
 \cref{prop:analytic:solution-h.solution,prop:analytic:solution-h.regularity,prop:analytic:solution-h.boundedness,prop:analytic:solution-h.lipschitz}
 in \cref{prop:analytic:solution-h} (applied with $d\curvearrowleft d$, $T\curvearrowleft T$,
 $L_1\curvearrowleft L_1$, $L_2\curvearrowleft L_2$, $L_3\curvearrowleft0$, $L_4\curvearrowleft L_1$,
 $L_5\curvearrowleft L_1$, $F\curvearrowleft F_d\circ Q$, $g\curvearrowleft u_d\hsparen{0,\cdot}$
 in the notation of \cref{prop:analytic:solution-h});
}{that there exists
$\mathfrak{u}=\hsparen{\mathfrak{u}\hsparen{t,x}}_{\hsparen{t,x}\in\hsbrackets{0,T}\times\R^d}
\in C\hsparen{\hsbrackets{0,T}\times\R^d,\R}$ which satisfies that
$\mathfrak{u}$ is a \mildsolution\ solution of $\hsparen{F_d\circ Q,u_d\hsparen{0,\cdot}}$,
that $\mathfrak{u}\vert_{\hsopenclosed{0,T}\times\R^d}\in C^{1,2}\hsparen{\hsopenclosed{0,T}\times\R^d,\R}$,
and that for all $t\in\hsbrackets{0,T}$ it holds that
$\supnorm{\mathfrak{u}\hsparen{t,\cdot}}_\infty\le e^{L_2t}\hsparen{1+t}L_1$ and
\begin{equation}\llabel{extended-solution}
 \lipconstant\hsparen{\mathfrak{u}\hsparen{t,\cdot}}\le e^{L_2t}L_1\dott
\end{equation}}
\argument{
 \lref{extended-solution};
 the fact that $\mathfrak{u}\hsparen{0,\cdot}=u_d\hsparen{0,\cdot}\in C^1\hsparen{\R^d,\R}$;
 the assumption that $\mathfrak r\ge1+e^{L_2T}\hsparen{T+2}L_1$;
}{that
\begin{equation}\llabel{eq:explicit:attained}
 \sup_{t\in\hsbrackets{0,T},\,x\in\R^d}
 \hsabs{\hsparen{\mathfrak{u}\hsparen{t,x},\hsparen{\grad[x]{\mathfrak{u}}}\hsparen{t,x}}}
 \le e^{L_2T}\hsparen{T+2}L_1\le\mathfrak{r}-1\dott
\end{equation}}
\argument{
 \lref{eq:explicit:radial-extension}; \lref{extended-solution}; \lref{eq:explicit:attained};
 the fact that $\mathfrak{u}=\heatP_{\cdot}u_d\hsparen{0,\cdot}+\heatJ_{\hsparen{F_d\circ Q}\hsparen{\mathfrak{u},\grad[x]{\mathfrak{u}}}}$;
 the fact that for all $s,r\in\hsparen{0,\infty}$, $b\in C\hsparen{\R^d,\R}$ with $\supnorm{b}_\infty<\infty$ it holds that
 $\heatP_s\hsparen{\heatP_r b}=\heatP_{s+r}b$;
 Fubini's theorem;
}{that for all $t\in\hsopenclosed{0,T}$, $h\in\hsparen{0,t}$, $x\in\R^d$ it holds that
\begin{equation}\llabel{extended-restart}
 \mathfrak{u}\hsparen{t,x}=\hsparen{\heatP_h\mathfrak{u}\hsparen{t-h,\cdot}}\hsparen{x}
 +\int_{t-h}^t\hsparen{\heatP_{t-s}F_d\hsparen{\mathfrak{u}\hsparen{s,\cdot},\hsparen{\grad[x]{\mathfrak{u}}}\hsparen{s,\cdot}}}\hsparen{x}\dd s\dott
\end{equation}}
\argument{
 \cref{set:cost:explicit.eq:cost:scheme:data}; \cref{set:cost:explicit.eq:cost:scheme:lipschitz};
 \cref{set:cost:explicit.seed-marginals};
 \lref{extended-solution}; \lref{eq:explicit:attained}; \lref{extended-restart};
 the fact that for all $s\in\hsopenclosed{0,T}$, $y\in\R^d$ it holds that
 $\hsabs{F_d\hsparen{\mathfrak{u}\hsparen{s,y},\hsparen{\grad[x]{\mathfrak{u}}}\hsparen{s,y}}}
 \le L_1+2\mathfrak r L_2=\Lambda_1$;
 \cref{lem:analytic:heat-h.gaussian} in \cref{lem:analytic:heat-h}
 (applied for every $t\in\hsopenclosed{0,T}$, $r\in\hsparen{0,t}$, $x\in\R^d$,
 $g\in\hsset{\mathfrak{u}\hsparen{t-r,\cdot},
 \hsparen{\R^d\ni y\mapsto F_d\hsparen{\mathfrak{u}\hsparen{t-r,y},\hsparen{\grad[x]{\mathfrak{u}}}\hsparen{t-r,y}}\in\R}}$ with
 $d\curvearrowleft d$, $T\curvearrowleft T$, $t\curvearrowleft r$, $x\curvearrowleft x$,
 $\hsparen{\Omega,\mathcal F,\Prob}\curvearrowleft\hsparen{\Omega,\mathcal F,\Prob}$,
 $G\curvearrowleft\xi_d^{\hsparen{5}}$, $h\curvearrowleft g$, $k\curvearrowleft0$, $m\curvearrowleft0$
 in the notation of \cref{lem:analytic:heat-h});
 Taylor's theorem;
 the fact that for all $h,\delta\in\hsparen{0,\infty}$ it holds that
 $\Prob\hsparen{\sqrt{2h}\hsabs{\xi_d^{\hsparen{5}}}>\delta}
 \le4h^2\delta^{-4}\E\hsbrackets{\hsabs{\xi_d^{\hsparen{5}}}^4}
 =4h^2\delta^{-4}d\hsparen{d+2}$;
 the dominated convergence theorem;
}{that for all $t\in\hsopenclosed{0,T}$, $x\in\R^d$ it holds that
\begin{equation}\llabel{extended-pde}
 \begin{aligned}
 \hsparen{\partial_t\mathfrak{u}}\hsparen{t,x}-\hsparen{\Delta_x\mathfrak{u}}\hsparen{t,x}
 =\lim_{h\searrow0}\frac{\mathfrak{u}\hsparen{t,x}-\hsparen{\heatP_h\mathfrak{u}\hsparen{t-h,\cdot}}\hsparen{x}}{h}=F_d\hsparen{\mathfrak{u}\hsparen{t,x},\hsparen{\grad[x]{\mathfrak{u}}}\hsparen{t,x}}\dott
 \end{aligned}
\end{equation}}
\argument{
 \lref{extended-solution};
 the assumption that $u_d$ is bounded;
 the assumption that $u_d\in C^{1,2}\hsparen{\hsbrackets{0,T}\times\R^d,\R}$;
 the fact that $\mathfrak{u}\hsparen{0,\cdot}=u_d\hsparen{0,\cdot}$;
 the fact that for all $a,R\in\hsparen{0,\infty}$, $t\in\hsbrackets{0,T}$, $x\in\R^d$ with $R\le\hsabs{x}$ it holds that
 $\hsbrackets{1+\hsabs{x}^2}^{-1}e^{-at}\hsabs{\hsparen{u_d-\mathfrak{u}}\hsparen{t,x}}
 \le\hsbrackets{1+R^2}^{-1}\supnorm{u_d-\mathfrak{u}}_\infty$;
 the extreme value theorem;
}{that for all $a\in\hsparen{0,\infty}$, $t\in\hsopenclosed{0,T}$, $x\in\R^d$ with $u_d\hsparen{t,x}\ne\mathfrak{u}\hsparen{t,x}$
there exist $s\in\hsopenclosed{0,T}$, $y\in\R^d$ such that
\begin{equation}\llabel{localization-maximum}
 0<\frac{e^{-as}\hsabs{\hsparen{u_d-\mathfrak{u}}\hsparen{s,y}}}{1+\hsabs{y}^2}
 =\sup_{r\in\hsbrackets{0,T},\,z\in\R^d}
 \frac{e^{-ar}\hsabs{\hsparen{u_d-\mathfrak{u}}\hsparen{r,z}}}{1+\hsabs{z}^2}\dott
\end{equation}}
\argument{
 \lref{extended-solution}; \lref{localization-maximum};
 the assumption that $u_d\in C^{1,2}\hsparen{\hsbrackets{0,T}\times\R^d,\R}$;
 the fact that for all $s\in\hsopenclosed{0,T}$, $r\in\hsparen{0,s}$, $g\in C^1\hsparen{\hsbrackets{r,s},\R}$
 with $g\hsparen{s}=\max_{h\in\hsbrackets{r,s}}g\hsparen{h}$ it holds that $g'\hsparen{s}\ge0$;
 the product rule;
}{that for all $a\in\hsparen{0,\infty}$, $t\in\hsopenclosed{0,T}$, $x\in\R^d$ with $u_d\hsparen{t,x}\ne\mathfrak{u}\hsparen{t,x}$
there exist $s\in\hsopenclosed{0,T}$, $y\in\R^d$ with $u_d\hsparen{s,y}\ne\mathfrak{u}\hsparen{s,y}$ such that
\begin{equation}\llabel{localization-contact}
 \textstyle
 \frac{\hsparen{\partial_t\hsparen{u_d-\mathfrak{u}}}\hsparen{s,y}}{\hsparen{u_d-\mathfrak{u}}\hsparen{s,y}}
 \ge a,\qquad
 \frac{\hsparen{\Delta_x\hsparen{u_d-\mathfrak{u}}}\hsparen{s,y}}{\hsparen{u_d-\mathfrak{u}}\hsparen{s,y}}
 \le\frac{2d}{1+\hsabs{y}^2},\qquad\text{and}\qquad
 \frac{\hsparen{\grad[x]{\hsparen{u_d-\mathfrak{u}}}}\hsparen{s,y}}{\hsparen{u_d-\mathfrak{u}}\hsparen{s,y}}
 =\frac{2y}{1+\hsabs{y}^2}\dott
\end{equation}}
\argument{
 \cref{set:cost:explicit.eq:cost:scheme:pde}; \lref{eq:explicit:attained}; \lref{extended-pde};
 the assumption that $F_d\in C^1\hsparen{\R^{d+1},\R}$;
 the fact that for all $v\in\R$, $p\in\R^d$ with $\hsabs{p}\le\hsabs{v}$ it holds that
 $\hsabs{\hsparen{v,p}}\le2\hsabs{v}$;
 the mean value theorem;
}{that for all $s\in\hsopenclosed{0,T}$, $y\in\R^d$ with
$\hsabs{\hsparen{\grad[x]{\hsparen{u_d-\mathfrak{u}}}}\hsparen{s,y}}\le\hsabs{\hsparen{u_d-\mathfrak{u}}\hsparen{s,y}}$
it holds that
\begin{equation}\llabel{localization-source}
 \hsabs{\hsparen{\hsparen{\partial_t-\Delta_x}\hsparen{u_d-\mathfrak{u}}}\hsparen{s,y}}
 \le 2\hsabs{\hsparen{u_d-\mathfrak{u}}\hsparen{s,y}}
 \hsparen[\bigg]{\sup_{z\in\R^{d+1},\,\hsabs{z}\le\mathfrak{r}+2\supnorm{u_d-\mathfrak{u}}_\infty}
 \hsabs{\hsparen{\grad{F_d}}\hsparen{z}}}\dott
\end{equation}}
\argument{
 \lref{localization-contact}; \lref{localization-source};
}{that for all $a\in\hsparen{0,\infty}$, $t\in\hsopenclosed{0,T}$, $x\in\R^d$ with $u_d\hsparen{t,x}\ne\mathfrak{u}\hsparen{t,x}$ it holds that
\begin{equation}\llabel{localization-contradiction}
 a\le 2d+2\hsparen[\bigg]{\sup_{z\in\R^{d+1},\,\hsabs{z}\le\mathfrak{r}+2\supnorm{u_d-\mathfrak{u}}_\infty}
 \hsabs{\hsparen{\grad{F_d}}\hsparen{z}}}\dott
\end{equation}}
\argument{
 \lref{extended-solution}; \lref{localization-contradiction};
 the assumption that $u_d$ is bounded;
 the assumption that $F_d\in C^1\hsparen{\R^{d+1},\R}$;
 the fact that $u_d\hsparen{0,\cdot}=\mathfrak{u}\hsparen{0,\cdot}$;
 the extreme value theorem;
}{that
\begin{equation}\llabel{localization-equality}
 u_d=\mathfrak{u}\dott
\end{equation}}
In the following let $\zeta\colon\R^{d+1}\to\R$ satisfy for all $z\in\R^{d+1}$ that
\begin{equation}\llabel{cutoff-polynomial}
 \zeta\hsparen{z}=1-10\hsparen{\varphi_d\hsparen{z}}^3
 +15\hsparen{\varphi_d\hsparen{z}}^4-6\hsparen{\varphi_d\hsparen{z}}^5\ifnocf.
\end{equation}
\cfload[.]
\startnewargseq
\argument{
 \cref{set:cost:explicit.eq:cost:scheme:cutoff}; \lref{cutoff-polynomial};
 the fact that for all $z\in\R^{d+1}$ with $\mathfrak r<\hsabs{z}<2\mathfrak r$ it holds that
 $\hsparen{\grad{\varphi_d}}\hsparen{z}=2\hsbrackets{3\mathfrak r^2}^{-1}z$ and
 $\operatornorm{\hsparen{\Hess{\varphi_d}}\hsparen{z}}_{\op}=2\hsbrackets{3\mathfrak r^2}^{-1}$;
 the chain rule;
}{that $\zeta\in C^2\hsparen{\R^{d+1},\R}$, that $0\le\zeta\le1$, that
 for all $z\in\R^{d+1}$ with $\hsabs{z}\le\mathfrak r$ it holds that $\zeta\hsparen{z}=1$,
 that for all $z\in\R^{d+1}$ with $\hsabs{z}\ge2\mathfrak r$ it holds that
 $\zeta\hsparen{z}=0$ and $\hsparen{\grad{\zeta}}\hsparen{z}=0$, that
\begin{equation}\llabel{local-cutoff-derivatives}
 \begin{aligned}
 \sup_{z\in\R^{d+1}}\hsabs{\hsparen{\grad{\zeta}}\hsparen{z}}
 &=\frac{2}{3\mathfrak{r}}\hsparen[\bigg]{\max_{a\in\hsbrackets{0,1}}\sqrt{1+3a}\,
 \hsabs[\bigg]{\frac{\dd}{\dd a}\hsbrackets{1-10a^3+15a^4-6a^5}}}\\
 &=\frac{20}{\mathfrak{r}}\hsparen[\bigg]{\max_{a\in\hsbrackets{0,1}}a^2\hsparen{1-a}^2\sqrt{1+3a}}
 \le\frac{40}{\mathfrak{r}}\hsparen[\bigg]{\max_{a\in\hsbrackets{0,1}}a^2\hsparen{1-a}^2}
 =\frac{5}{2\mathfrak{r}},
 \end{aligned}
\end{equation}
and that
\begin{equation}\llabel{cutoff-hessian}
 \begin{aligned}
 \sup_{z\in\R^{d+1}}\operatornorm{\hsparen{\Hess{\zeta}}\hsparen{z}}_{\op}
 &\le\frac{16}{9\mathfrak{r}^2}\hsparen[\bigg]{\max_{a\in\hsbrackets{0,1}}
 \hsabs[\bigg]{\frac{\dd}{\dd a}\hsbrackets{-30a^2\hsparen{1-a}^2}}}
 +\frac{20}{\mathfrak{r}^2}\hsparen[\bigg]{\max_{a\in\hsbrackets{0,1}}a^2\hsparen{1-a}^2}\\
 &=\frac{320}{3\mathfrak{r}^2}\hsparen[\bigg]{\max_{a\in\hsbrackets{0,1}}a\hsparen{1-a}\hsabs{1-2a}}
 +\frac{5}{4\mathfrak{r}^2}=\frac{160}{9\sqrt{3}\mathfrak{r}^2}+\frac{5}{4\mathfrak{r}^2}
 \le\frac{12}{\mathfrak{r}^2}\dott
 \end{aligned}
\end{equation}}
\argument{
 \cref{set:cost:explicit.eq:cost:scheme:data};
 \cref{set:cost:explicit.eq:cost:scheme:lipschitz};
 \cref{set:cost:explicit.eq:cost:scheme:cutoff};
 \lref{cutoff-polynomial}; \lref{local-cutoff-derivatives}; \lref{cutoff-hessian};
 the assumption that $F_d\in C^1\hsparen{\R^{d+1},\R}$;
 the fact that $\zeta\in C^2\hsparen{\R^{d+1},\R}$ and $0\le\zeta\le1$;
 the fact that for all $z\in\R^{d+1}$ with $\hsabs{z}\le2\mathfrak r$ it holds that
 $\hsabs{F_d\hsparen{z}}\le\Lambda_1$ and $\hsabs{\hsparen{\grad{F_d}}\hsparen{z}}\le L_2$;
 the product rule;
 the fundamental theorem of calculus;
}{that $f_d=\zeta F_d$, that $f_d\in C^1\hsparen{\R^{d+1},\R}$, that
 for all $z\in\R^{d+1}$ with $\hsabs{z}\ge2\mathfrak r$ it holds that
 $f_d\hsparen{z}=0$ and $\hsparen{\grad{f_d}}\hsparen{z}=0$, and that for all $z,y\in\R^{d+1}$ with $\max\hsset{\hsabs{z},\hsabs{y}}\le2\mathfrak{r}$ it holds that
\begin{equation}\llabel{local-cutoff-modulus}
 \hsabs{\hsparen{\grad{f_d}}\hsparen{z}-\hsparen{\grad{f_d}}\hsparen{y}}
 \le\hsparen[\bigg]{L_3+\frac{5L_2}{\mathfrak{r}}+\frac{12\Lambda_1}{\mathfrak{r}^2}}\hsabs{z-y}\dott
\end{equation}}
\argument{
 \cref{set:cost:explicit.eq:cost:scheme:data}; \cref{set:cost:explicit.eq:cost:scheme:lipschitz};
 \lref{local-cutoff-derivatives}; \lref{local-cutoff-modulus};
 the fact that $f_d=\zeta F_d$ and $0\le\zeta\le1$;
 the fact that for all $z\in\R^{d+1}$ with $\hsabs{z}\le2\mathfrak r$ it holds that
 $\hsabs{F_d\hsparen{z}}\le\Lambda_1$ and $\hsabs{\hsparen{\grad{F_d}}\hsparen{z}}\le L_2$;
 the fact that for all $z\in\R^{d+1}$ with $\hsabs{z}\ge2\mathfrak r$ it holds that
 $f_d\hsparen{z}=0$ and $\hsparen{\grad{f_d}}\hsparen{z}=0$;
 the product rule; the mean value theorem;
 the fact that for all $z,y\in\R^{d+1}$ with $\hsabs{z}<2\mathfrak r<\hsabs{y}$ there exists $t\in\hsparen{0,1}$ such that
 $\hsabs{z+t\hsparen{y-z}}=2\mathfrak r$;
}{that
\begin{equation}\llabel{eq:explicit:cutoff-bounds}
 \supnorm{f_d}_\infty\le\Lambda_1,\qquad
 \lipconstant\hsparen{f_d}\le L_2+\frac{5\Lambda_1}{2\mathfrak r}=\Lambda_2,
 \qquad\text{and}\qquad \lipconstant\hsparen{\grad{f_d}}\le\Lambda_3\dott
\end{equation}}
\argument{
 \lref{eq:explicit:radial-extension}; \lref{extended-solution}; \lref{eq:explicit:attained}; \lref{localization-equality};
 the fact that $f_d=\zeta F_d$;
 the fact that for all $z\in\R^{d+1}$ with $\hsabs{z}\le\mathfrak{r}$ it holds that $\zeta\hsparen{z}=1$;
 the fact that $\mathfrak{u}$ is a \mildsolution\ solution of $\hsparen{F_d\circ Q,u_d\hsparen{0,\cdot}}$;
}{that $u_d$ is a \mildsolution\ solution of $\hsparen{f_d,u_d\hsparen{0,\cdot}}$ and that for all
 $t\in\hsbrackets{0,T}$, $x\in\R^d$ it holds that
\begin{equation}\llabel{localized-mild-solution}
 u_d\hsparen{t,x}=\hsparen{\heatP_t u_d\hsparen{0,\cdot}}\hsparen{x}
 +\heatJ_{f_d\hsparen{u_d,\grad[x]{u_d}}}\hsparen{t,x}\dott
\end{equation}}
\argument{
 \cref{set:cost:explicit.eq:cost:scheme:data}; \cref{set:cost:explicit.seed-marginals};
 \lref{gaussian-averages}; \lref{eq:explicit:cutoff-bounds};
 \cref{lem:oracle:curvature.smoothness,lem:oracle:curvature.derivatives} in \cref{lem:oracle:curvature}
 (applied with $d\curvearrowleft d+1$, $L\curvearrowleft\Lambda_2$,
 $K\curvearrowleft\Lambda_3$, $\delta\curvearrowleft\hsbrackets{n\hsparen{d+1}}^{-1}$, $f\curvearrowleft f_d$,
 $\hsparen{\Omega,\mathcal A,\Prob}\curvearrowleft\hsparen{\Omega,\mathcal F,\Prob}$,
 $G\curvearrowleft\xi_{d+1}^{\hsparen{5}}$, $\Phi\curvearrowleft\mathbf f$
 in the notation of \cref{lem:oracle:curvature});
 the fact that for all $\beta\in\hsparen{\N_0}^d$ it holds that
 $\int_{\R^d}\hsparen[\big]{\sup_{h\in\R^d,\,\hsabs{h}\le1}\hsabs{\partial_x^\beta\hsparen{e^{-\hsabs{x+h}^2/2}}}}\dd x<\infty$;
 the dominated convergence theorem;
}{that $\mathbf g\in C^\infty\hsparen{\R^d,\R}$, that $\mathbf f\in C^\infty\hsparen{\R^{d+1},\R}$,
and that for all $\alpha\in\hsparen{\N_0}^{d+1}$, $\beta\in\hsparen{\N_0}^d$ it holds that
\begin{equation}\llabel{smoothed-derivatives}
 \supnorm{\partial^\alpha\mathbf f}_\infty+\supnorm{\partial^\beta\mathbf g}_\infty<\infty\dott
\end{equation}}
\argument{
 \cref{set:cost:explicit.eq:cost:scheme:data}; \cref{set:cost:explicit.seed-marginals};
 \lref{gaussian-averages}; \lref{eq:explicit:cutoff-bounds}; \lref{smoothed-derivatives};
 \cref{lem:oracle:curvature.bounds,lem:oracle:curvature.lipschitz} in \cref{lem:oracle:curvature}
 (applied with $d\curvearrowleft d+1$, $L\curvearrowleft\Lambda_2$, $K\curvearrowleft\Lambda_3$,
 $\delta\curvearrowleft\hsbrackets{n\hsparen{d+1}}^{-1}$, $f\curvearrowleft f_d$,
 $\hsparen{\Omega,\mathcal A,\Prob}\curvearrowleft\hsparen{\Omega,\mathcal F,\Prob}$,
 $G\curvearrowleft\xi_{d+1}^{\hsparen{5}}$, $\Phi\curvearrowleft\mathbf f$
 in the notation of \cref{lem:oracle:curvature});
 Jensen's inequality; the Cauchy--Schwarz inequality;
}{that
\begin{equation}\llabel{smoothed-data}
 \supnorm{\mathbf f}_\infty\le\Lambda_1,\qquad
 \max\hsset{\supnorm{\mathbf g}_\infty,\lipconstant\hsparen{\mathbf g}}\le L_1,
\end{equation}
\begin{equation}\llabel{smoothed-lipschitz}
 \lipconstant\hsparen{\mathbf f}\le\Lambda_2,\qquad
 \lipconstant\hsparen{\grad{\mathbf f}}\le\Lambda_3,\qquad
 \supnorm{\mathbf f-f_d}_\infty\le\frac{\Lambda_2}{n\sqrt{d+1}},
\end{equation}
and
\begin{equation}\llabel{local-smoothing-biases}
 \supnorm{\mathbf g-u_d\hsparen{0,\cdot}}_\infty
 \le\frac{L_1\E\hsbrackets[\big]{\hsabs{\xi_d^{\hsparen{5}}}}}{n\hsparen{d+1}}
 \le\frac{L_1\sqrt d}{n\hsparen{d+1}}
 \le\frac{L_1}{n\sqrt{d+1}}\dott
\end{equation}}
\argument{
 \lref{smoothed-data}; \lref{smoothed-lipschitz};
 \cref{prop:analytic:solution-h.solution} in \cref{prop:analytic:solution-h}
 (applied with $d\curvearrowleft d$, $T\curvearrowleft T$, $L_1\curvearrowleft\Lambda_1$, $L_2\curvearrowleft\Lambda_2$,
 $L_3\curvearrowleft0$, $L_4\curvearrowleft L_1$, $L_5\curvearrowleft L_1$,
 $F\curvearrowleft\mathbf f$, $g\curvearrowleft\mathbf g$ in the notation of \cref{prop:analytic:solution-h});
}{that there exists $\mathbf{u}_n=\hsparen{\mathbf{u}_n\hsparen{t,x}}_{\hsparen{t,x}\in\hsbrackets{0,T}\times\R^d}
\in C\hsparen{\hsbrackets{0,T}\times\R^d,\R}$ which satisfies that $\mathbf{u}_n$ is a \mildsolution\ solution of
$\hsparen{\mathbf f,\mathbf g}$\dott}
\startnewargseq
\argument{
 \cref{set:cost:explicit.eq:cost:scheme:data};
 \lref{eq:explicit:cutoff-bounds}; \lref{localized-mild-solution}; \lref{smoothed-data}; \lref{smoothed-lipschitz};
 \lref{local-smoothing-biases};
 the fact that $\mathbf{u}_n$ is a \mildsolution\ solution of $\hsparen{\mathbf f,\mathbf g}$;
 \cref{lem:analytic:comparison-h} (applied with $d\curvearrowleft d$, $T\curvearrowleft T$,
 $F_1\curvearrowleft\mathbf{f}$, $F_2\curvearrowleft f_d$, $g_1\curvearrowleft\mathbf{g}$,
 $g_2\curvearrowleft u_d\hsparen{0,\cdot}$, $u_1\curvearrowleft \mathbf{u}_n$, $u_2\curvearrowleft u_d$,
 $L_1\curvearrowleft\Lambda_2$, $L_2\curvearrowleft0$, $L_3\curvearrowleft L_1$,
 $L_4\curvearrowleft\hsbrackets{n\sqrt{d+1}}^{-1}L_1$, $L_5\curvearrowleft\hsbrackets{n\sqrt{d+1}}^{-1}\Lambda_2$
 in the notation of \cref{lem:analytic:comparison-h});
}{that
\begin{equation}\llabel{eq:explicit:smoothing-error}
 \sup_{t\in\hsbrackets{0,T},\,x\in\R^d}\hsabs{\mathbf{u}_n\hsparen{t,x}-u_d\hsparen{t,x}}
 \le \frac{e^{\Lambda_2 T}\hsparen{L_1+T\Lambda_2}}{n\sqrt{d+1}}
 \le \frac{e^{\Lambda_2 T}\hsparen{L_1+T\Lambda_2}}n\dott
\end{equation}}
\argument{
 \cref{set:cost:explicit.eq:cost:scheme:clamp};
 the fact that for all $r\in\hsclosedopen{0,\infty}$ it holds that $2\mathfrak R r\le\mathfrak R^2+r^2$;
 the fact that for all $z\in\R^{d+1}$ with $\hsabs{z}\le\mathfrak R$ it holds that $\psi_d\hsparen{z}=z$;
 the fact that for all $z\in\R^{d+1}$ with $\hsabs{z}>\mathfrak R$ it holds that
 $\operatornorm{\psi_d'\hsparen{z}}_{\op}=2\hsbrackets{\mathfrak R^2+\hsabs{z}^2}^{-1}\mathfrak R^2\le1$;
 the fundamental theorem of calculus;
 the fact that for all $x,y\in\R^{d+1}$ with $x\ne y$ it holds that
 $\#\hsset{a\in\hsbrackets{0,1}\colon\hsabs{x+a\hsparen{y-x}}=\mathfrak R}\le2$;
}{that
\begin{equation}\llabel{explicit-clamp}
 \lipconstant\hsparen{\psi_d}\le1
 \qquad\text{and}\qquad
 \supnorm{\psi_d}_\infty\le\mathfrak R\dott
\end{equation}}
We claim that for all $j\in\N_0$, $\alpha\in\hsparen{\N_0}^d$ it holds that
\begin{equation}\llabel{picard-derivatives}
 \partial_x^\alpha v_j\in C\hsparen{\hsbrackets{0,T}\times\R^d,\R}
 \qquad\text{and}\qquad \supnorm{\partial_x^\alpha v_j}_\infty<\infty.
\end{equation}
We now prove \lref{picard-derivatives} by induction on $j\in\N_0$.
For the base case $j=0$:
\startnewargseq
\argument{\lref{scalar-picard};}{that for all $\alpha\in\hsparen{\N_0}^d$ it holds that
\begin{equation}\llabel{picard-base}
 \partial_x^\alpha v_0=0\qquad\text{and}\qquad \supnorm{\partial_x^\alpha v_0}_\infty=0\dott
\end{equation}}
This proves \lref{picard-derivatives} in the base case $j=0$.
For the induction step we assume that there exists $\ell\in\N_0$ which satisfies for all
$\alpha\in\hsparen{\N_0}^d$ that
\begin{equation}\llabel{picard-hypothesis}
 \partial_x^\alpha v_\ell\in C\hsparen{\hsbrackets{0,T}\times\R^d,\R}
 \qquad\text{and}\qquad \supnorm{\partial_x^\alpha v_\ell}_\infty<\infty\ifnocf.
\end{equation}
\cfload[.]
\startnewargseq
\argument{
 \lref{scalar-picard}; \lref{smoothed-derivatives}; \lref{picard-hypothesis};
 the chain rule;
 \cref{lem:analytic:heat-differentiation.regularity,lem:analytic:heat-differentiation.bound}
 in \cref{lem:analytic:heat-differentiation} (applied with $d\curvearrowleft d$, $T\curvearrowleft T$,
 $h\curvearrowleft\mathbf g$, $k\curvearrowleft\hsparen{\hsopenclosed{0,T}\times\R^d\ni\hsparen{s,y}\mapsto
 \mathbf f\hsparen{v_\ell\hsparen{s,y},\hsparen{\grad[x]{v_\ell}}\hsparen{s,y}}\in\R}$,
 $u\curvearrowleft v_{\ell+1}$ in the notation of \cref{lem:analytic:heat-differentiation});
}{that for all $\alpha\in\hsparen{\N_0}^d$ it holds that
\begin{equation}\llabel{picard-step}
 \partial_x^\alpha v_{\ell+1}\in C\hsparen{\hsbrackets{0,T}\times\R^d,\R}
 \qquad\text{and}\qquad \supnorm{\partial_x^\alpha v_{\ell+1}}_\infty<\infty\dott
\end{equation}}
\argument{\lref{picard-base}; \lref{picard-step}; induction;}{\lref{picard-derivatives}\dott}

\startnewargseq
\argument{
 \lref{scalar-picard}; \lref{smoothed-derivatives}; \lref{smoothed-data}; \lref{smoothed-lipschitz}; \lref{picard-derivatives};
 the fact that $\mathbf{u}_n$ is a \mildsolution\ solution of $\hsparen{\mathbf f,\mathbf g}$;
 \cref{lem:analytic:picard-h.radius,lem:analytic:picard-h.factorial} in \cref{lem:analytic:picard-h}
 (applied for every $t\in\hsbrackets{0,T}$, $x\in\R^d$ with
 $d\curvearrowleft d$, $T\curvearrowleft T$, $t\curvearrowleft t$, $x\curvearrowleft x$,
 $L_1\curvearrowleft\Lambda_1$, $L_2\curvearrowleft\Lambda_2$, $L_3\curvearrowleft L_1$, $L_4\curvearrowleft L_1$,
 $R\curvearrowleft\hsparen{\hsparen{L_1+T\Lambda_1}^2+\hsparen{L_1+2\Lambda_1\hsparen{T/\pi}^{1/2}}^2}^{1/2}$,
 $A\curvearrowleft\Lambda_{12}$, $\Phi\curvearrowleft\mathbf f$, $g\curvearrowleft\mathbf g$,
 $u\curvearrowleft \mathbf{u}_n$, $\hsparen{v_j}_{j\in\N_0}\curvearrowleft\hsparen{v_j}_{j\in\N_0}$
 in the notation of \cref{lem:analytic:picard-h});
 the fact that $2\hsparen{T/\pi}^{1/2}\le T+1$;
 the assumption that $\mathfrak R\ge1+2L_1+\hsparen{2T+1}\hsparen{L_1+2\mathfrak r L_2}$;
 the fact that $\Lambda_1=L_1+2\mathfrak r L_2$;
}{that for all $j\in\N_0$, $t\in\hsbrackets{0,T}$, $x\in\R^d$ it holds that
\begin{equation}\llabel{picard-clamp-radius}
 \hsabs{\hsparen{v_j\hsparen{t,x},\hsparen{\grad[x]{v_j}}\hsparen{t,x}}}
 \le 2L_1+\hsparen[\bigg]{T+2\hsparen[\bigg]{\frac T\pi}^{1/2}}\Lambda_1<\mathfrak R
\end{equation}
and
\begin{equation}\llabel{picard-value-error}
 \Gamma\hsparen[\bigg]{\frac{j+2}{2}}\hsabs{v_j\hsparen{t,x}-\mathbf{u}_n\hsparen{t,x}}
 \le\mathfrak R\hsparen{\Lambda_{12}}^j\dott
\end{equation}}
In the following for every $i\in\N$ let
$\hsparen{\mathbf U_i,\mathbf G_i}\colon\R^d\times\Omega\to\R\times\R^d$ satisfy for all $x\in\R^d$ that
\begin{equation}\llabel{raw-initial}
 \hsparen{\mathbf U_i\hsparen{x},\mathbf G_i\hsparen{x}}
 =\Phi_{d,n,d}^{u_d\hsparen{0,\cdot}}\hsparen{x,\xi_d^{\hsparen{2,i,1}}},
\end{equation}
let $\mathbf D\colon\R^d\times\R\times\R^{d+1}\to\R^{2d+1}$ satisfy for all
$p\in\R^d$, $a\in\R$, $w=\hsparen{w_1,w_2}\in\R\times\R^d$ that
\begin{equation}\llabel{coefficient-transform}
 \mathbf D\hsparen{p,a,w}=\hsparen{w_2,a-\hsinner{p,w_2},w_1p},
\end{equation}
and for every $i\in\N$ let $\mathbf Y_i\colon\R^{d+1}\times\Omega\to\R^{2d+1}$ satisfy for all
$z\in\R^{d+1}$, $w=\hsparen{w_1,w_2}\in\R\times\R^d$ with $w=\psi_d\hsparen{z}$ that
\begin{equation}\llabel{raw-coefficient}
 \mathbf Y_i\hsparen{z}=\mathbf D\hsparen[\big]{w_2,\mathsf a_{d,n,i}^{\hsparen{1}}\hsparen{z},
 \hsparen{\mathsf b_{d,n,i}^{\hsparen{1}}\hsparen{z},\mathsf c_{d,n,i}^{\hsparen{1}}\hsparen{z}}}\ifnocf.
\end{equation}
\cfload[.]
\startnewargseq
\argument{
 \cref{set:cost:explicit.eq:cost:scheme:data}; \cref{set:cost:explicit.seed-marginals};
 \cref{set:cost:explicit.eq:cost:scheme:observation}; \lref{gaussian-averages}; \lref{raw-initial};
 \cref{lem:oracle:symmetric.means,lem:oracle:symmetric.moment,lem:oracle:symmetric.boundedness}
 in \cref{lem:oracle:symmetric} (applied for every $i\in\N$, $x\in\R^d$ with
 $d\curvearrowleft d$, $L\curvearrowleft L_1$, $s\curvearrowleft\hsbrackets{n\hsparen{d+1}}^{-1}$, $w\curvearrowleft x$,
 $f\curvearrowleft u_d\hsparen{0,\cdot}$,
 $\hsparen{\Omega,\mathcal A,\Prob}\curvearrowleft\hsparen{\Omega,\mathcal F,\Prob}$,
 $G\curvearrowleft\xi_d^{\hsparen{2,i,1}}$, $\Phi\curvearrowleft\mathbf g$,
 $U\curvearrowleft\mathbf U_i\hsparen{x}$, $V\curvearrowleft\mathbf G_i\hsparen{x}$
 in the notation of \cref{lem:oracle:symmetric});
}{that for all $i\in\N$, $x\in\R^d$ it holds that
\begin{equation}\llabel{initial-pair-bound}
 \E\hsbrackets{\hsparen{\mathbf U_i\hsparen{x},\mathbf G_i\hsparen{x}}}
 =\hsparen{\mathbf g\hsparen{x},\hsparen{\grad{\mathbf g}}\hsparen{x}}\qquad
 \text{and}\qquad
 \E\hsbrackets{\hsabs{\hsparen{\mathbf U_i\hsparen{x},\mathbf G_i\hsparen{x}}}^2}
 \le\hsparen{2d+5}\hsparen{L_1}^2\dott
\end{equation}}
\argument{
 \cref{set:cost:explicit.seed-marginals}; \cref{set:cost:explicit.eq:cost:scheme:observation};
 \cref{set:cost:explicit.eq:cost:scheme:paired-observation};
 \lref{gaussian-averages}; \lref{eq:explicit:cutoff-bounds};
 \cref{lem:oracle:symmetric.means,lem:oracle:symmetric.moment,lem:oracle:symmetric.boundedness}
 in \cref{lem:oracle:symmetric} (applied for every $i\in\N$, $z\in\R^{d+1}$ with
 $d\curvearrowleft d+1$, $L\curvearrowleft\Lambda_2$, $s\curvearrowleft\hsbrackets{n\hsparen{d+1}}^{-1}$, $w\curvearrowleft\psi_d\hsparen{z}$,
 $f\curvearrowleft f_d$, $\hsparen{\Omega,\mathcal A,\Prob}\curvearrowleft\hsparen{\Omega,\mathcal F,\Prob}$,
 $G\curvearrowleft\xi_{d+1}^{\hsparen{3,i,1}}$, $\Phi\curvearrowleft\mathbf f$,
 $U\curvearrowleft\mathsf a_{d,n,i}^{\hsparen{1}}\hsparen{z}$,
 $V\curvearrowleft\hsparen{\mathsf b_{d,n,i}^{\hsparen{1}}\hsparen{z},\mathsf c_{d,n,i}^{\hsparen{1}}\hsparen{z}}$
 in the notation of \cref{lem:oracle:symmetric});
}{that for all $i\in\N$, $z,w\in\R^{d+1}$ with $w=\psi_d\hsparen{z}$ it holds that
\begin{equation}\llabel{coefficient-pair-mean}
 \E\hsbrackets{\hsparen{\mathsf a_{d,n,i}^{\hsparen{1}}\hsparen{z},\mathsf b_{d,n,i}^{\hsparen{1}}\hsparen{z},
 \mathsf c_{d,n,i}^{\hsparen{1}}\hsparen{z}}}
 =\hsparen{\mathbf f\hsparen{w},\hsparen{\grad{\mathbf f}}\hsparen{w}},
\end{equation}
\begin{equation}\llabel{coefficient-pair-bound}
 \hsabs{\mathsf a_{d,n,i}^{\hsparen{1}}\hsparen{z}}\le\Lambda_1,
 \qquad\text{and}\qquad
 \E\hsbrackets{\hsabs{\hsparen{\mathsf b_{d,n,i}^{\hsparen{1}}\hsparen{z},\mathsf c_{d,n,i}^{\hsparen{1}}\hsparen{z}}}^2}
 \le2\hsparen{d+3}\hsparen{\Lambda_2}^2\dott
\end{equation}}
\argument{
 \lref{coefficient-transform}; the Cauchy--Schwarz inequality; the triangle inequality;
}{that for all $p,q\in\R^d$, $a,b\in\R$, $v,w\in\R^{d+1}$ it holds that
\begin{equation}\llabel{transform-estimate}
 \hsabs{\mathbf D\hsparen{p,a,v}-\mathbf D\hsparen{q,b,w}}
 \le\hsabs{a-b}+\hsparen{1+\hsabs{p}}\hsabs{v-w}+\hsabs{w}\hsabs{p-q}\dott
\end{equation}}
\argument{
 \lref{mean-coefficient}; \lref{smoothed-data}; \lref{smoothed-lipschitz}; \lref{explicit-clamp};
 \lref{coefficient-transform}; \lref{raw-coefficient}; \lref{coefficient-pair-mean}; \lref{coefficient-pair-bound}; \lref{transform-estimate};
 Minkowski's inequality;
}{that for all $i\in\N$, $z,y\in\R^{d+1}$ it holds that
\begin{equation}\llabel{transform-mean}
 \E\hsbrackets{\mathbf Y_i\hsparen{z}}=H\hsparen{z},\qquad \hsabs{H\hsparen{z}}\le\Lambda_5,
\end{equation}
\begin{equation}\llabel{transform-moment}
 \LpNorm{\mathbf Y_i\hsparen{z}}_{L^2\hsparen{\Prob;\R^{2d+1}}}
 \le\Lambda_1+\hsparen{1+\mathfrak R}\sqrt{2d+6}\Lambda_2\le\sqrt{2d+6}\Lambda_5,
\end{equation}
and
\begin{equation}\llabel{transform-modulus}
 \hsabs{H\hsparen{z}-H\hsparen{y}}\le
 \hsbrackets{2\Lambda_2+\hsparen{1+\mathfrak R}\Lambda_3}\hsabs{\psi_d\hsparen{z}-\psi_d\hsparen{y}}
 \le\Lambda_8\hsabs{z-y}\dott
\end{equation}}
\argument{
 \cref{set:cost:explicit.eq:cost:scheme:observations};
 \cref{set:cost:explicit.eq:cost:scheme:coefficient-map};
 \lref{seed-product-law}; \lref{smoothed-data}; \lref{smoothed-lipschitz}; \lref{raw-initial}; \lref{raw-coefficient};
 \lref{initial-pair-bound}; \lref{transform-mean}; \lref{transform-moment}; \lref{transform-modulus};
 the fact that for all $x\in\R^d$, $z\in\R^{d+1}$ it holds that
 $\hsparen{\mathbf U_i\hsparen{x},\mathbf G_i\hsparen{x},\mathbf Y_i\hsparen{z}}$, $i\in\N$, are \iid;
 Bienaym\'e's identity;
}{that for all $x\in\R^d$, $z\in\R^{d+1}$ it holds that
\begin{equation}\llabel{coefficient-observation-moment}
 \E\hsbrackets{\hsabs{\mathcal A_{d,n}^{\hsparen{1}}\hsparen{x}}^2}
 \le\frac{\hsparen{6d+5}\hsparen{L_1}^2}{2d}\le\hsparen{\Lambda_4}^2,\qquad
 \E\hsbrackets{\hsabs{\mathcal H_{d,n}^{\hsparen{1}}\hsparen{z}}^2}
 \le\frac{\hsparen{2d+3}\hsparen{\Lambda_5}^2}{d}\le\hsparen{\Lambda_6}^2,
\end{equation}
\begin{equation}\llabel{eq:explicit:oracle-bounds}
 \E\hsbrackets{\mathcal A_{d,n}^{\hsparen{1}}\hsparen{x}}
 =\hsparen{\mathbf g\hsparen{x},\hsparen{\grad{\mathbf g}}\hsparen{x}},\qquad
 \E\hsbrackets{\mathcal H_{d,n}^{\hsparen{1}}\hsparen{z}}=H\hsparen{z},
 \qquad\text{and}\qquad \lipconstant\hsparen{H}\le\Lambda_8\dott
\end{equation}}
\argument{the fact that $\Lambda_9=\max\hsset{1,2\pi^2\hsparen{\Lambda_7}^2/\mathrm e,36\pi^4\hsparen{\Lambda_7}^4T}$;
}{that
\begin{equation}\llabel{weight-bound}
 \max\hsset[\Bigg]{\pi \Lambda_7\hsparen{2\mathrm e \Lambda_9}^{-1/2},
 \pi \Lambda_7\hsparen[\bigg]{\frac32}^{1/2}T^{1/4}\hsparen{\Lambda_9}^{-1/4}}\le\frac12\dott
\end{equation}}
In the following for every $\vartheta\in\Theta$ let
$\mathcal U^\vartheta=\sigma\hsparen{\xi_d^{\hsparen{2,i}\mathbin{\tupleconcat}\vartheta\mathbin{\tupleconcat}\hsparen{0}}\colon i\in\N\cap\hsbrackets{1,2d}}$
and let $\mathbf I^\vartheta\colon\hsbrackets{0,T}\times\R^d\times\Omega\to\R^{d+1}$ and
$\mathbf J^\vartheta\colon\hsbrackets{0,T}\times\R^d\times\R^d\times\Omega\to\R^{d+1}$
satisfy for all $t\in\hsopenclosed{0,T}$, $x,y\in\R^d$ that
\begin{equation}\llabel{heat-fields-zero}
 \mathbf I^\vartheta\hsparen{0,x}=\mathcal A_{d,n}^{\vartheta\mathbin{\tupleconcat}\hsparen{0}}\hsparen{x},\qquad
 \mathbf J^\vartheta\hsparen{0,x,y}=0,
\end{equation}
\begin{equation}\llabel{explicit-heat-fields}
 \mathbf I^\vartheta\hsparen{t,x}=\mathcal A_{d,n}^{\vartheta\mathbin{\tupleconcat}\hsparen{0}}\hsparen{x+\sqrt{2t}\,\xi_d^{\hsparen{0}\mathbin{\tupleconcat}\vartheta}},
 \qquad\text{and}\qquad
 \mathbf J^\vartheta\hsparen{t,x,y}=\frac{\hsinner{y,\xi_d^{\hsparen{0}\mathbin{\tupleconcat}\vartheta}}}{\sqrt2}\mathbf I^\vartheta\hsparen{t,x},
\end{equation}
for every $j\in\hsset{0,1,\ldots,\nu_n}$ let $\eta_j\in\hsbrackets{0,\infty}$ satisfy
\begin{equation}\llabel{weighted-state-moment}
 \begin{aligned}
 \eta_j=\max\hsset[\Bigg]{&
 \sup_{s\in\hsopenclosed{0,\sqrt T},\,x\in\R^d}e^{-\Lambda_9 s^2}
 \LpNorm{\mathbf B_j^{\hsparen{1}}\hsparen{s,x,0}}_{L^{2-j/\hsparen{8\nu_n}}\hsparen{\Prob;\R^{d+1}}},\\
 &\sup_{s\in\hsopenclosed{0,\sqrt T},\,x\in\R^d}\sup_{y\in\R^d\backslash\hsset{0}}
 \frac{e^{-\Lambda_9 s^2}}{\hsabs{y}}
 \LpNorm{\mathbf B_j^{\hsparen{1},2}\hsparen{s,x,y}}_{L^{2-j/\hsparen{8\nu_n}}\hsparen{\Prob;\R^{d+1}}}},
 \end{aligned}
\end{equation}
for every $j\in\hsset{1,2,\ldots,\nu_n}$ let
$\mathfrak B_j,\mathbf K_j\in\R$ satisfy
\begin{equation}\llabel{coefficient-normalization}
 \mathfrak B_j=\frac{\Lambda_6}{2}\hsparen{\nu_n}^{5\hsparen{8\nu_n-j}/\hsparen{64\nu_n-4j}}
 =\hsparen{12\mathbf K_j\Lambda_{10}+3\Lambda_6}\hsparen[\bigg]{\frac{64e^2\nu_n}{\ln2}}^{8\nu_n/\hsparen{16\nu_n-j}}
\end{equation}
and let $\mathbb{T}_j\colon\hsbrackets{0,\sqrt T}\times\R^d\times\Omega\to\R^{2d+1}$
satisfy for all $s\in\hsbrackets{0,\sqrt T}$, $y\in\R^d$ that
\begin{equation}\llabel{coefficient-average}
 \mathbb{T}_j\hsparen{s,y}
 =\frac{64\nu_n}{\hsparen{32\nu_n+1}\hsceil{\hsparen{\nu_n}^{5/4}}}\sum_{i=1}^{\hsceil{\hsparen{\nu_n}^{5/4}}}
 \hsparen[\bigg]{\frac{64\nu_n}{32\nu_n-1}}^{\mathbf L_i^{\hsparen{1,1}}}
 \sum_{b=0}^1\hsparen{-1}^b\mathbf P_{j,\mathbf L_i^{\hsparen{1,1}}-b}^{\hsparen{1,1,2+b,i}}\hsparen{s,y},
\end{equation}
and for every $j\in\hsset{0,1,\ldots,\nu_n}$, $\vartheta\in\Theta$
let $Y_j^\vartheta\colon\hsbrackets{0,T}\times\R^d\times\Omega\to\R^{d+1}$ and
$Z_j^\vartheta\colon\hsbrackets{0,T}\times\R^d\times\R^d\times\Omega\to\R^{d+1}$ satisfy
for all $t\in\hsopenclosed{0,T}$, $x,y\in\R^d$ that
\begin{equation}\llabel{zero-time-fields}
 Y_j^\vartheta\hsparen{0,x}=\mathbf1_{\N}\hsparen{j}\mathcal A_{d,n}^{\vartheta\mathbin{\tupleconcat}\hsparen{0}}\hsparen{x},\qquad
 Z_j^\vartheta\hsparen{0,x,y}=0,
\end{equation}
\begin{equation}\llabel{positive-time-fields}
 Y_j^\vartheta\hsparen{t,x}=\mathbf B_j^{\vartheta,1}\hsparen{\sqrt t,x,0},
 \qquad\text{and}\qquad
 Z_j^\vartheta\hsparen{t,x,y}=\mathbf B_j^{\vartheta,2}\hsparen{\sqrt t,x,y}\ifnocf.
\end{equation}
\cfload[.]
We claim that for all $j\in\hsset{0,1,\ldots,\nu_n}$, $\vartheta\in\Theta$,
$\tau\in\hsopenclosed{0,\sqrt T}$, $x,y\in\R^d$ it holds that
\begin{equation}\llabel{joint-address-law}
 \begin{aligned}
 &\hsparen{\mathbf C_j^\vartheta\hsparen{\tau,x},X_d^\vartheta\hsparen{\tau,x},
 Y_j^\vartheta\hsparen{\tau^2,x},Z_j^\vartheta\hsparen{\tau^2,x,y},\mathbf W_j^\vartheta}_*\hsparen{\Prob}\\
 &=\hsparen{\mathbf C_j^{\hsparen{1}}\hsparen{\tau,x},X_d^{\hsparen{1}}\hsparen{\tau,x},
 Y_j^{\hsparen{1}}\hsparen{\tau^2,x},Z_j^{\hsparen{1}}\hsparen{\tau^2,x,y},\mathbf W_j^{\hsparen{1}}}_*\hsparen{\Prob}.
 \end{aligned}
\end{equation}
We now prove \lref{joint-address-law} by induction on $j\in\hsset{0,1,\ldots,\nu_n}$.
For the base case $j=0$:
\startnewargseq
\argument{
 \cref{set:cost:explicit.eq:cost:scheme:angles};
 \lref{ideal-initial-values}; \lref{ideal-fields}; \lref{seed-product-law}; \lref{position-measurability};
 \lref{positive-time-fields};
}{that for all $\vartheta\in\Theta$, $\tau\in\hsopenclosed{0,\sqrt T}$, $x,y\in\R^d$ it holds that
\begin{equation}\llabel{address-law-base}
 \begin{aligned}
 &\hsparen{\mathbf C_0^\vartheta\hsparen{\tau,x},X_d^\vartheta\hsparen{\tau,x},
 Y_0^\vartheta\hsparen{\tau^2,x},Z_0^\vartheta\hsparen{\tau^2,x,y},\mathbf W_0^\vartheta}_*\hsparen{\Prob}\\
 &=\hsparen{\mathbf C_0^{\hsparen{1}}\hsparen{\tau,x},X_d^{\hsparen{1}}\hsparen{\tau,x},
 Y_0^{\hsparen{1}}\hsparen{\tau^2,x},Z_0^{\hsparen{1}}\hsparen{\tau^2,x,y},\mathbf W_0^{\hsparen{1}}}_*\hsparen{\Prob}\dott
 \end{aligned}
\end{equation}}
This proves \lref{joint-address-law} in the base case $j=0$.
For the induction step we assume that there exists $\ell\in\hsset{0,1,\ldots,\nu_n-1}$
which satisfies for all $\vartheta\in\Theta$, $\tau\in\hsopenclosed{0,\sqrt T}$, $x,y\in\R^d$ that
\begin{equation}\llabel{address-law-hypothesis}
 \begin{aligned}
 &\hsparen{\mathbf C_\ell^\vartheta\hsparen{\tau,x},X_d^\vartheta\hsparen{\tau,x},
 Y_\ell^\vartheta\hsparen{\tau^2,x},Z_\ell^\vartheta\hsparen{\tau^2,x,y},\mathbf W_\ell^\vartheta}_*\hsparen{\Prob}\\
 &=\hsparen{\mathbf C_\ell^{\hsparen{1}}\hsparen{\tau,x},X_d^{\hsparen{1}}\hsparen{\tau,x},
 Y_\ell^{\hsparen{1}}\hsparen{\tau^2,x},Z_\ell^{\hsparen{1}}\hsparen{\tau^2,x,y},\mathbf W_\ell^{\hsparen{1}}}_*\hsparen{\Prob}.
 \end{aligned}
\end{equation}
\startnewargseq
\argument{
 \cref{set:cost:explicit.eq:cost:scheme:paired-observation};
 \cref{set:cost:explicit.eq:cost:scheme:observations}; \cref{set:cost:explicit.eq:cost:scheme:coefficient-map};
 \cref{set:cost:explicit.eq:cost:scheme:angles};
 \lref{ideal-levels}; \lref{auxiliary-level-estimates}; \lref{ideal-coefficients};
 \lref{ideal-state}; \lref{ideal-charge}; \lref{ideal-fields}; \lref{seed-product-law}; \lref{ideal-law};
 \lref{root-seeds}; \lref{root-independence}; \lref{position-measurability}; \lref{state-measurability};
 \lref{positive-time-fields}; \lref{address-law-hypothesis};
 the fact that for all $\vartheta\in\Theta$, $b,c\in\N_0$ with $b\ne c$ it holds that
 $\mathfrak I_{\vartheta\mathbin{\tupleconcat}\hsparen{b}}\cap\mathfrak I_{\vartheta\mathbin{\tupleconcat}\hsparen{c}}=\varnothing$;
 the fact that for all $\vartheta\in\Theta$ it holds that
 $\sigma\hsparen{\mathbf L_i^\vartheta\colon i\in\N}$ and
 $\sigma\hsparen{\bigcup_{b=0}^\infty\mathscr F_{\vartheta\mathbin{\tupleconcat}\hsparen{b}}}$ are independent;
 Dynkin's $\pi$-$\lambda$ theorem; Fubini's theorem;
}{that for all $\vartheta\in\Theta$, $\tau\in\hsopenclosed{0,\sqrt T}$, $x,y\in\R^d$ it holds that
\begin{equation}\llabel{address-law-step}
 \begin{aligned}
 &\hsparen{\mathbf C_{\ell+1}^\vartheta\hsparen{\tau,x},X_d^\vartheta\hsparen{\tau,x},
 Y_{\ell+1}^\vartheta\hsparen{\tau^2,x},Z_{\ell+1}^\vartheta\hsparen{\tau^2,x,y},\mathbf W_{\ell+1}^\vartheta}_*\hsparen{\Prob}\\
 &=\hsparen{\mathbf C_{\ell+1}^{\hsparen{1}}\hsparen{\tau,x},X_d^{\hsparen{1}}\hsparen{\tau,x},
 Y_{\ell+1}^{\hsparen{1}}\hsparen{\tau^2,x},Z_{\ell+1}^{\hsparen{1}}\hsparen{\tau^2,x,y},\mathbf W_{\ell+1}^{\hsparen{1}}}_*\hsparen{\Prob}\dott
 \end{aligned}
\end{equation}}
\argument{\lref{address-law-base}; \lref{address-law-step}; induction;}{\lref{joint-address-law}\dott}

\startnewargseq
\argument{
 \lref{joint-address-law};
}{that for all $j\in\hsset{1,2,\ldots,\nu_n}$, $\vartheta\in\Theta$, $\tau\in\hsopenclosed{0,\sqrt T}$, $x\in\R^d$ it holds that
\begin{equation}\llabel{explicit-address-law}
 \hsparen{\mathbf C_j^\vartheta\hsparen{\tau,x},X_d^\vartheta\hsparen{\tau,x}}_*\hsparen{\Prob}
 =\hsparen{\mathbf C_j^{\hsparen{1}}\hsparen{\tau,x},X_d^{\hsparen{1}}\hsparen{\tau,x}}_*\hsparen{\Prob}
\end{equation}
and that for all $j\in\hsset{0,1,\ldots,\nu_n}$, $\vartheta\in\Theta$, $t\in\hsopenclosed{0,T}$, $x,y\in\R^d$ it holds that
\begin{equation}\llabel{explicit-state-address-law}
 \hsparen{Y_j^\vartheta\hsparen{t,x},Z_j^\vartheta\hsparen{t,x,y}}_*\hsparen{\Prob}
 =\hsparen{Y_j^{\hsparen{1}}\hsparen{t,x},Z_j^{\hsparen{1}}\hsparen{t,x,y}}_*\hsparen{\Prob}\dott
\end{equation}}
\argument{
 \cref{set:cost:explicit.seed-marginals}; \cref{set:cost:explicit.eq:cost:scheme:angles};
 \cref{set:cost:explicit.oracle-inputs}; \cref{set:cost:explicit.scalar-oracles};
 the fact that for all $\vartheta\in\Theta$, $\omega\in\Omega$ it holds that
 $\hsabs{\xi_2^{\hsparen{4}\mathbin{\tupleconcat}\vartheta}\hsparen{\omega}}^2>0$;
 \cref{lem:oracle:arcsine.law} in \cref{lem:oracle:arcsine} (applied for every $\vartheta\in\Theta$ with
 $\hsparen{\Omega,\mathcal F,\Prob}\curvearrowleft\hsparen{\Omega,\mathcal F,\Prob}$,
 $\mathcal D\curvearrowleft\hsparen{\coord{\mathfrak D_d}{\hsparen{4,2,1,\hsparen{4}\mathbin{\tupleconcat}\vartheta}},
 \allowbreak\coord{\mathfrak D_d}{\hsparen{4,2,2,\hsparen{4}\mathbin{\tupleconcat}\vartheta}}}$,
 $A\curvearrowleft\hsparen{\Omega\ni\omega\mapsto\coord{\xi_2^{\hsparen{4}\mathbin{\tupleconcat}\vartheta}\hsparen{\omega}}{1}\in\R}$,
 $B\curvearrowleft\hsparen{\Omega\ni\omega\mapsto\coord{\xi_2^{\hsparen{4}\mathbin{\tupleconcat}\vartheta}\hsparen{\omega}}{2}\in\R}$,
 $a\curvearrowleft\alpha^\vartheta$, $b\curvearrowleft\beta^\vartheta$ in the notation of \cref{lem:oracle:arcsine});
}{that for all $\vartheta\in\Theta$ it holds that
\begin{equation}\llabel{explicit-angle-law}
 \hsparen{\alpha^\vartheta}^2+\hsparen{\beta^\vartheta}^2=1
 \qquad\text{and}\qquad
 \hsparen{\hsparen{\alpha^\vartheta}^2}_*\hsparen{\Prob}=\operatorname{Beta}\hsparen[\bigg]{\frac12,\frac12}\dott
\end{equation}}
\argument{
 \cref{set:cost:explicit.eq:cost:scheme:observation};
 \cref{set:cost:explicit.eq:cost:scheme:observations};
 \lref{seed-product-law}; \lref{smoothed-derivatives}; \lref{coefficient-observation-moment}; \lref{eq:explicit:oracle-bounds};
 \lref{heat-fields-zero}; \lref{explicit-heat-fields};
 the fact that for all $\vartheta\in\Theta$ it holds that
 $\mathcal A_{d,n}^{\vartheta\mathbin{\tupleconcat}\hsparen{0}}$ is
 $\hsparen{\mathcal B\hsparen{\R^d}\otimes\mathcal U^\vartheta}/\mathcal B\hsparen{\R^{d+1}}$-measurable;
 the fact that for all $\vartheta\in\Theta$, $A\in\mathcal U^\vartheta$,
 $D\in\sigma\hsparen{\xi_d^{\hsparen{0}\mathbin{\tupleconcat}\vartheta}}$ it holds that
 $\Prob\hsparen{A\cap D}=\Prob\hsparen{A}\Prob\hsparen{D}$;
 the fact that for all $\vartheta\in\Theta$, $x\in\R^d$ it holds that
 $\hsparen{\mathcal A_{d,n}^{\vartheta\mathbin{\tupleconcat}\hsparen{0}}\hsparen{x}}_*\hsparen{\Prob}
 =\hsparen{\mathcal A_{d,n}^{\hsparen{1}}\hsparen{x}}_*\hsparen{\Prob}$;
 \cref{prop:rec:interface-realization.heat,prop:rec:interface-realization.heat-bound,prop:rec:interface-realization.mark,prop:rec:interface-realization.mark-bound} in \cref{prop:rec:interface-realization} (applied for every $\vartheta\in\Theta$, $t\in\hsopenclosed{0,T}$, $x,y\in\R^d$ with
 $\hsparen{\Omega,\mathcal S,\Prob}\curvearrowleft\hsparen{\Omega,\mathcal F,\Prob}$, $T\curvearrowleft T$, $d\curvearrowleft d$, $\mathfrak C\curvearrowleft\Lambda_4$,
 $\varphi\curvearrowleft\mathbf g$, $\mathcal G\curvearrowleft\mathcal U^\vartheta$,
 $X\curvearrowleft\mathcal A_{d,n}^{\vartheta\mathbin{\tupleconcat}\hsparen{0}}$, $\xi\curvearrowleft\xi_d^{\hsparen{0}\mathbin{\tupleconcat}\vartheta}$,
 $\mathcal A\curvearrowleft\mathbf I^\vartheta$, $\mathcal E\curvearrowleft\mathbf J^\vartheta$,
 $t\curvearrowleft t$, $x\curvearrowleft x$, $y\curvearrowleft y$
 in the notation of \cref{prop:rec:interface-realization});
}{that for all $\vartheta\in\Theta$, $t\in\hsopenclosed{0,T}$, $x,y\in\R^d$ it holds that
\cfadd{def:rec:directional}
\begin{equation}\llabel{explicit-heat-expectations}
 \E\hsbrackets{\mathbf I^\vartheta\hsparen{t,x}}=\hsparen{\heatP_t\hsparen{\mathbf g,\grad{\mathbf g}}}\hsparen{x},
 \qquad
 \E\hsbrackets{\mathbf J^\vartheta\hsparen{t,x,y}}=\sqrt t\,\hsparen{\mathbb{D}_y\heatP_t\hsparen{\mathbf g,\grad{\mathbf g}}}\hsparen{x},
\end{equation}
\begin{equation}\llabel{explicit-heat-moments}
 \LpNorm{\mathbf I^\vartheta\hsparen{t,x}}_{L^2\hsparen{\Prob;\R^{d+1}}}\le\Lambda_4
 \qquad\text{and}\qquad
 \LpNorm{\mathbf J^\vartheta\hsparen{t,x,y}}_{L^2\hsparen{\Prob;\R^{d+1}}}
 \le\frac{\Lambda_4\hsabs{y}}{\sqrt2}\dott
\end{equation}}
\argument{
 \lref{ideal-levels}; \lref{seed-product-law}; \lref{ideal-law}; \lref{root-seeds}; \lref{root-independence};
 the fact that for all $\theta,\eta\in\Theta$ it holds that $\theta\ne\theta\mathbin{\tupleconcat}\eta$;
 Dynkin's $\pi$-$\lambda$ theorem;
}{that for all $\theta\in\Theta$, $m\in\N$, $a=\hsparen{a_1,\ldots,a_m}\in\hsparen{\N_0}^m$,
 $D\in\sigma\hsparen{\bigcup_{b=0}^\infty\mathscr F_{\theta\mathbin{\tupleconcat}\hsparen{b}}}$ it holds that
\begin{equation}\llabel{level-factorization}
 \Prob\hsparen[\big]{D\cap\cap_{i=1}^m\hsparen{\mathbf L_i^\theta}^{-1}\hsparen{\hsset{a_i}}}
 =\Prob\hsparen{D}\prod_{i=1}^m\Prob\hsparen{\mathbf L_i^\theta=a_i},
\end{equation}
and that for all $\theta\in\Theta$, $m\in\N$, $a=\hsparen{a_1,\ldots,a_m}\in\hsparen{\N_0}^m$,
$\hsparen{D_1,\ldots,D_m}\in\prod_{i=1}^m\sigma\hsparen{\mathscr F_{\theta\mathbin{\tupleconcat}\hsparen{2,i}}
\cup\mathscr F_{\theta\mathbin{\tupleconcat}\hsparen{3,i}}}$ it holds that
\begin{equation}\llabel{level-data-factorization}
 \Prob\hsparen[\big]{\cap_{i=1}^m\hsparen[\big]{D_i\cap\hsparen{\mathbf L_i^\theta}^{-1}\hsparen{\hsset{a_i}}}}
 =\prod_{i=1}^m\hsbrackets[\big]{\Prob\hsparen{D_i}\Prob\hsparen{\mathbf L_i^\theta=a_i}}\dott
\end{equation}}
\argument{
 \lref{scalar-picard}; \lref{smoothed-derivatives}; \lref{picard-derivatives};
 the chain rule; the dominated convergence theorem;
}{that for all $j\in\hsset{0,1,\ldots,\nu_n-1}$, $t\in\hsbrackets{0,T}$, $x\in\R^d$
it holds that $\hsparen[\big]{\mathbf f\hsparen{v_j,\grad[x]{v_j}},
\grad[x]{\hsbrackets{\mathbf f\hsparen{v_j,\grad[x]{v_j}}}}}$ is bounded and measurable and that
\begin{equation}\llabel{explicit-vector-picard}
 \begin{aligned}
 \textstyle\hsparen{v_{j+1},\grad[x]{v_{j+1}}}\hsparen{t,x}
 =\hsparen{\heatP_t\hsparen{\mathbf g,\grad{\mathbf g}}}\hsparen{x}+\int_0^t\hsparen[\big]{\heatP_{t-s}\hsparen[\big]{\mathbf f\hsparen{v_j,\grad[x]{v_j}},
 \grad[x]{\hsbrackets{\mathbf f\hsparen{v_j,\grad[x]{v_j}}}}}\hsparen{s,\cdot}}\hsparen{x}\dd s\dott
 \end{aligned}
\end{equation}}
We claim that for all $x\in\R^d$ with $\nu_n\ge\hsparen{144\Lambda_{11}/\Lambda_6}^{20}$ it holds that
\begin{equation}\llabel{eq:explicit:root-mean}
 \E\hsbrackets{\mathbf B_{\nu_n}^{\hsparen{1}}\hsparen{\sqrt T,x,0}}
 =\hsparen{v_{\nu_n},\grad[x]{v_{\nu_n}}}\hsparen{T,x}
 \qquad\text{and}\qquad
 \LpNorm{\mathbf B_{\nu_n}^{\hsparen{1}}\hsparen{\sqrt T,x,0}}_{L^{15/8}\hsparen{\Prob;\R^{d+1}}}
 \le\Lambda_{10}.
\end{equation}
In the following assume $\nu_n\ge\hsparen{144\Lambda_{11}/\Lambda_6}^{20}$ \cfload.
\startnewargseq
\argument{
 \lref{coefficient-normalization};
 the assumption that $\nu_n\ge\hsparen{144\Lambda_{11}/\Lambda_6}^{20}$;
 the fact that $\Lambda_{10}\ge1$, $64e^2<36^{15/8}\ln2$, and $2\Lambda_{11}\ge12\Lambda_8\Lambda_{10}+3\Lambda_6$;
 the fact that for all $j\in\hsset{1,2,\ldots,\nu_n}$ it holds that $2-\frac{j}{8\nu_n}\in\hsbrackets{15/8,2}$
 and $\frac{8\nu_n-5j}{64\nu_n-4j}\ge\frac1{20}$;
}{that for all $j\in\hsset{1,2,\ldots,\nu_n}$ it holds that
\begin{equation}\llabel{coefficient-scale-bound}
 12\mathbf K_j\Lambda_{10}+3\Lambda_6\ge\frac{\Lambda_6\hsparen{\nu_n}^{1/20}}{72}\ge2\Lambda_{11},
\end{equation}
\begin{equation}\llabel{auxiliary-replication-count}
 \mathbf K_j\ge\Lambda_8,
 \qquad\text{and}\qquad
 \hsceil[\Bigg]{\hsparen[\bigg]{\frac{2\mathfrak B_j}{\Lambda_6}}^{\hsparen{16\nu_n-j}/\hsparen{8\nu_n-j}}}=\hsceil{\hsparen{\nu_n}^{5/4}}\dott
\end{equation}}
\argument{
 \lref{weighted-state-moment};
}{that for all $j\in\hsset{1,2,\ldots,\nu_n}$ with $\eta_{j-1}\le e^{-\Lambda_9 T}\Lambda_{10}$ it holds that
\begin{equation}\llabel{coefficient-input-bound}
 \sup_{s\in\hsopenclosed{0,\sqrt T},\,y\in\R^d}
 \LpNorm{\mathbf B_{j-1}^{\hsparen{1}}\hsparen{s,y,0}}_{L^{2-\hsparen{j-1}/\hsparen{8\nu_n}}\hsparen{\Prob;\R^{d+1}}}
 \le e^{\Lambda_9 T}\eta_{j-1}\le\Lambda_{10}\dott
\end{equation}}
\begingroup
\setlength{\rightskip}{0pt plus 1fil}%
\argument{
 \cref{set:cost:explicit.eq:cost:scheme:allocations};
 \cref{set:cost:explicit.eq:cost:scheme:paired-observation}; \cref{set:cost:explicit.eq:cost:scheme:coefficient-map};
 \lref{ideal-levels}; \lref{ideal-initial-values}; \lref{auxiliary-level-estimates}; \lref{ideal-fields}; \lref{seed-product-law}; \lref{ideal-law};
 \lref{root-seeds}; \lref{root-independence}; \lref{state-measurability};
 \lref{coefficient-observation-moment}; \lref{eq:explicit:oracle-bounds};
 \lref{coefficient-normalization}; \lref{coefficient-average}; \lref{positive-time-fields};
 \lref{explicit-state-address-law}; \lref{level-factorization}; \lref{level-data-factorization}; \lref{auxiliary-replication-count}; \lref{coefficient-input-bound};
 the fact that $\hsbrackets{64\nu_n}^{-1}\hsparen{32\nu_n-1}=1/2-\hsbrackets{64\nu_n}^{-1}
 \in\mathbb Q\cap\hsbrackets{1/2-\hsbrackets{64\nu_n}^{-1},1/2-\hsbrackets{256\nu_n}^{-1}}$;
 the fact that for all $j\in\hsset{1,2,\ldots,\nu_n}$, $s\in\hsopenclosed{0,\sqrt T}$, $y\in\R^d$,
 $b\in\hsset{0,1}$, $i\in\N$ it holds that
 $\hsparen{\mathbf B_{j-1}^{\hsparen{1,1,2+b,i,1,1}}\hsparen{s,y,0}}_*\hsparen{\Prob}
 =\hsparen{\mathbf B_{j-1}^{\hsparen{1}}\hsparen{s,y,0}}_*\hsparen{\Prob}$;
 the fact that for all $b\in\hsset{0,1}$, $i,k\in\N$ it holds that
 $\mathcal H_{d,n}^{\hsparen{1,1,2+b,i,0,k}}$ is
 $\hsparen{\mathcal B\hsparen{\R^{d+1}}\otimes\mathscr F_{\hsparen{1,1,2+b,i,0}}}/\mathcal B\hsparen{\R^{2d+1}}$-measurable;
 the fact that for all $z\in\R^{d+1}$, $b\in\hsset{0,1}$, $i\in\N$ it holds that
 $\hsparen{\mathcal H_{d,n}^{\hsparen{1,1,2+b,i,0,1}}\hsparen{z}}_*\hsparen{\Prob}
 =\hsparen{\mathcal H_{d,n}^{\hsparen{1}}\hsparen{z}}_*\hsparen{\Prob}$;
 the fact that for all $j\in\hsset{1,2,\ldots,\nu_n}$, $\ell,i\in\N$,
 $s\in\hsopenclosed{0,\sqrt T}$, $y\in\R^d$ it holds that
 $\mathbf P_{j,\ell}^{\hsparen{1,1,2,i}}\hsparen{s,y}$ and
 $\mathbf P_{j,\ell-1}^{\hsparen{1,1,3,i}}\hsparen{s,y}$ are independent;
 the fact that for all $j\in\hsset{1,2,\ldots,\nu_n}$, $s\in\hsopenclosed{0,\sqrt T}$,
 $y\in\R^d$, $b\in\hsset{0,1}$, $i\in\N$ it holds that
 $\mathbf B_{j-1}^{\hsparen{1,1,2+b,i,1,k}}\hsparen{s,y,0}$, $k\in\N$, are \iid\
 and that $\sigma\hsparen{\mathbf B_{j-1}^{\hsparen{1,1,2+b,i,1,k}}\hsparen{s,y,0}\colon k\in\N}$
 and $\mathscr F_{\hsparen{1,1,2+b,i,0}}$ are independent;
 the fact that for all $z\in\R^{d+1}$, $b\in\hsset{0,1}$, $i\in\N$ it holds that
 $\mathcal H_{d,n}^{\hsparen{1,1,2+b,i,0,k}}\hsparen{z}$, $k\in\N$, are \iid;
 Dynkin's $\pi$-$\lambda$ theorem;
 \cref{lem:sample:modulus.output,lem:sample:modulus.moment} in \cref{lem:sample:modulus}
 (applied for every $j\in\hsset{r\in\N\cap\hsbrackets{1,\nu_n}\colon\eta_{r-1}\le e^{-\Lambda_9 T}\Lambda_{10}}$, $s\in\hsopenclosed{0,\sqrt T}$, $y\in\R^d$ with
 $\hsparen{\Omega,\mathcal S,\Prob}\curvearrowleft\hsparen{\Omega,\mathcal F,\Prob}$, $d\curvearrowleft d+1$, $\mathfrak d\curvearrowleft2d+1$,
 $n\curvearrowleft\nu_n$, $j\curvearrowleft j$, $\theta\curvearrowleft1/8$, $q\curvearrowleft\hsbrackets{64\nu_n}^{-1}\hsparen{32\nu_n-1}$,
 $X\curvearrowleft\mathbf B_{j-1}^{\hsparen{1}}\hsparen{s,y,0}$, $\mathbf H\curvearrowleft H$,
 $L\curvearrowleft \mathbf K_j$, $M\curvearrowleft\Lambda_{10}$, $\mathscr A\curvearrowleft\Lambda_6$,
 $\mathfrak B\curvearrowleft\mathfrak B_j$, $\mathcal R\curvearrowleft\hsceil{\hsparen{\nu_n}^{5/4}}$, $Y\curvearrowleft\mathbb{T}_j\hsparen{s,y}$,
 $\hsparen{\mathfrak p_k}_{k\in\hsset{0,1,\ldots,n}}\curvearrowleft\hsparen{2-\hsbrackets{8\nu_n}^{-1}k}_{k\in\hsset{0,1,\ldots,\nu_n}}$,
 $\mathcal H\curvearrowleft\mathcal H_{d,n}^{\hsparen{1}}$,
 $\hsparen{\mathcal J_i}_{i\in\N}\curvearrowleft\hsparen{\mathbf L_i^{\hsparen{1,1}}}_{i\in\N}$,
 $\hsparen{\mathcal G_{\ell,b,i}}_{\ell\in\N_0,\,b\in\hsset{0,1},\,i\in\N\cap\hsbrackets{1,\mathcal R}}
 \allowbreak\curvearrowleft\allowbreak\hsparen{\mathscr F_{\hsparen{1,1,2+b,i,0}}}_{\ell\in\N_0,\,b\in\hsset{0,1},\,i\in\N\cap\hsbrackets{1,\hsceil{\hsparen{\nu_n}^{5/4}}}}$,
 $\hsparen{\mathcal Z_{\ell,k,b,i}}_{\ell\in\N_0,\,k\in\N\cap\hsbrackets{1,2^\ell},\,b\in\hsset{0,1},\,i\in\N\cap\hsbrackets{1,\mathcal R}}
 \allowbreak\curvearrowleft\allowbreak\hsparen{\mathbf B_{j-1}^{\hsparen{1,1,2+b,i,1,k}}\hsparen{s,y,0}}_{\ell\in\N_0,\,k\in\N\cap\hsbrackets{1,2^\ell},\,b\in\hsset{0,1},\,i\in\N\cap\hsbrackets{1,\hsceil{\hsparen{\nu_n}^{5/4}}}}$,
 $\hsparen{\mathsf H_{\ell,k,b,i}}_{\ell\in\N_0,\,k\in\N\cap\hsbrackets{1,2^\ell},\,b\in\hsset{0,1},\,i\in\N\cap\hsbrackets{1,\mathcal R}}
 \allowbreak\curvearrowleft\allowbreak\hsparen{\mathcal H_{d,n}^{\hsparen{1,1,2+b,i,0,k}}}_{\ell\in\N_0,\,k\in\N\cap\hsbrackets{1,2^\ell},\,b\in\hsset{0,1},\,i\in\N\cap\hsbrackets{1,\hsceil{\hsparen{\nu_n}^{5/4}}}}$,
 $\hsparen{P_{\ell,i},Q_{\ell,i}}_{\ell\in\N_0,\,i\in\N\cap\hsbrackets{1,\mathcal R}}\allowbreak\curvearrowleft\allowbreak
 \hsparen{\mathbf P_{j,\ell}^{\hsparen{1,1,2,i}}\hsparen{s,y},\allowbreak
 \mathbf P_{j,\ell}^{\hsparen{1,1,3,i}}\hsparen{s,y}}_{\ell\in\N_0,\,i\in\N\cap\hsbrackets{1,\hsceil{\hsparen{\nu_n}^{5/4}}}}$,
 $\hsparen{Z_{\ell,b,i}}_{\ell\in\N_0,\,b\in\hsset{0,1},\,i\in\N\cap\hsbrackets{1,\mathcal R}}\allowbreak\curvearrowleft\allowbreak
 \hsparen[\big]{2^{-\ell}\textstyle\sum_{k=1}^{2^\ell}
 \mathbf B_{j-1}^{\hsparen{1,1,2+b,i,1,k}}\hsparen{s,y,0}}_{\ell\in\N_0,\,b\in\hsset{0,1},\,i\in\N\cap\hsbrackets{1,\hsceil{\hsparen{\nu_n}^{5/4}}}}$,
 $\hsparen{\Delta_{\ell,i}}_{\ell\in\N_0,\,i\in\N\cap\hsbrackets{1,\mathcal R}}\allowbreak\curvearrowleft\allowbreak
 \hsparen[\big]{\textstyle\sum_{b=0}^{\min\hsset{1,\ell}}\hsparen{-1}^b
 \mathbf P_{j,\ell-b}^{\hsparen{1,1,2+b,i}}\hsparen{s,y}}_{\ell\in\N_0,\,i\in\N\cap\hsbrackets{1,\hsceil{\hsparen{\nu_n}^{5/4}}}}$,
 $\mathcal M\curvearrowleft\sum_{i=1}^{\hsceil{\hsparen{\nu_n}^{5/4}}}
 \hsparen{2^{\mathbf L_i^{\hsparen{1,1}}}+\hsfloor{2^{\mathbf L_i^{\hsparen{1,1}}-1}}}$,
 $\hsparen{\mathcal A_i}_{i\in\N\cap\hsbrackets{1,\mathcal R}}\allowbreak\curvearrowleft\allowbreak
 \hsparen[\big]{\sigma\hsparen[\big]{\mathscr F_{\hsparen{1,1,2,i,0}}\cup\mathscr F_{\hsparen{1,1,3,i,0}}\cup\allowbreak
 \sigma\hsparen{\mathbf B_{j-1}^{\hsparen{1,1,2+b,i,1,k}}\hsparen{s,y,0}\colon
 b\in\hsset{0,1},\,k\in\N}}}_{i\in\N\cap\hsbrackets{1,\hsceil{\hsparen{\nu_n}^{5/4}}}}$
 in the notation of \cref{lem:sample:modulus});
}{that for all $j\in\hsset{1,2,\ldots,\nu_n}$, $s\in\hsopenclosed{0,\sqrt T}$, $y\in\R^d$
with $\eta_{j-1}\le e^{-\Lambda_9 T}\Lambda_{10}$ it holds that
\begin{equation}\llabel{coefficient-average-bounds}
 \E\hsbrackets{\mathbb{T}_j\hsparen{s,y}}=H\hsparen{\E\hsbrackets{\mathbf B_{j-1}^{\hsparen{1}}\hsparen{s,y,0}}}
 \qquad\text{and}\qquad
 \LpNorm{\mathbb{T}_j\hsparen{s,y}}_{L^{2-j/\hsparen{8\nu_n}}\hsparen{\Prob;\R^{2d+1}}}\le2\Lambda_6\dott
\end{equation}}
\endgroup
\argument{
 \lref{ideal-levels}; \lref{auxiliary-level-estimates}; \lref{ideal-coefficients}; \lref{ideal-fields};
 \lref{seed-product-law}; \lref{root-seeds}; \lref{position-measurability}; \lref{state-measurability};
 \lref{coefficient-average}; \lref{explicit-angle-law}; \lref{coefficient-average-bounds};
 the fact that for all $j\in\hsset{1,2,\ldots,\nu_n}$, $D\in\mathcal B\hsparen{\R^{2d+1}}$ it holds that
 $\hsparen{\mathbb{T}_j}^{-1}\hsparen{D}\in
 \mathcal B\hsparen{\hsbrackets{0,\sqrt T}\times\R^d}\otimes\mathscr F_{\hsparen{1,1}}$;
 the fact that for all $\tau\in\hsopenclosed{0,\sqrt T}$, $x\in\R^d$, $A\in\mathscr F_{\hsparen{1,1}}$,
 $D\in\sigma\hsparen{X_d^{\hsparen{1}}\hsparen{\tau,x}}$ it holds that $\Prob\hsparen{A\cap D}=\Prob\hsparen{A}\Prob\hsparen{D}$;
 Fubini's theorem;
}{that for all $j\in\hsset{1,2,\ldots,\nu_n}$, $\tau\in\hsopenclosed{0,\sqrt T}$, $x\in\R^d$
with $\eta_{j-1}\le e^{-\Lambda_9 T}\Lambda_{10}$ it holds $\Prob$-a.s.\ that
$\mathbf C_j^{\hsparen{1}}\hsparen{\tau,x}=\mathbb{T}_j\hsparen{X_d^{\hsparen{1}}\hsparen{\tau,x}}$,
\begin{equation}\llabel{conditional-coefficient-mean}
 \E\hsbrackets{\mathbf C_j^{\hsparen{1}}\hsparen{\tau,x}\mid\sigma\hsparen{X_d^{\hsparen{1}}\hsparen{\tau,x}}}
 =H\hsparen[\bigg]{\hsparen[\bigg]{\int_\Omega\mathbf B_{j-1}^{\hsparen{1}}\hsparen{\cdot,0,\omega}\,\Prob\hsparen{\dd\omega}}
 \hsparen{X_d^{\hsparen{1}}\hsparen{\tau,x}}},
\end{equation}
and
\begin{equation}\llabel{conditional-coefficient-bound}
 \hsparen[\Big]{\E\hsbrackets{\hsabs{\mathbf C_j^{\hsparen{1}}\hsparen{\tau,x}}^{2-j/\hsparen{8\nu_n}}\mid\sigma\hsparen{X_d^{\hsparen{1}}\hsparen{\tau,x}}}}^{8\nu_n/\hsparen{16\nu_n-j}}
 \le2\Lambda_6=\Lambda_7\dott
\end{equation}}
\argument{
 \cref{set:cost:explicit.eq:cost:scheme:angles}; \lref{explicit-angle-law};
 \cref{lem:rec:arcsine} (applied for every $\tau\in\hsopenclosed{0,\sqrt T}$ with
 $\hsparen{\Omega,\mathcal F,\Prob}\curvearrowleft
 \hsparen[\big]{\hsparen{0,1},\mathcal B\hsparen{\hsparen{0,1}},
 \operatorname{Beta}\hsparen{1/2,1/2}\big|_{\mathcal B\hsparen{\hsparen{0,1}}}}$,
 $V\curvearrowleft\mathrm{id}_{\hsparen{0,1}}$, $a\curvearrowleft\Lambda_9\tau^2$
 in the notation of \cref{lem:rec:arcsine});
 H\"older's inequality;
 the fact that for all $v\in\hsclosedopen{0,\infty}$ it holds that
 $\sqrt v e^{-\Lambda_9 v}\le\hsparen{2\mathrm e \Lambda_9}^{-1/2}$;
}{that for all $\tau\in\hsopenclosed{0,\sqrt T}$, $p\in\hsbrackets{1,2}$ it holds that
\begin{equation}\llabel{arcsine-weights}
 \tau\beta^{\hsparen{1}}e^{-\Lambda_9\tau^2\hsparen{\beta^{\hsparen{1}}}^2}\le\hsparen{2\mathrm e \Lambda_9}^{-1/2}
\end{equation}
and
\begin{equation}\llabel{arcsine-moment}
 \begin{aligned}
 \tau\LpNorm{e^{-\Lambda_9\tau^2\hsparen{\beta^{\hsparen{1}}}^2}}_{L^p\hsparen{\Prob;\R}}
 &\le\tau\hsparen[\bigg]{\int_0^1\frac{e^{-2\Lambda_9\tau^2\hsparen{1-r}}}{\pi\sqrt{r\hsparen{1-r}}}\dd r}^{1/2}\le\sqrt3\,\tau\hsparen{1+\Lambda_9\tau^2}^{-1/4}
 \le\sqrt3\,\hsparen[\bigg]{\frac{T}{\Lambda_9}}^{1/4}\dott
 \end{aligned}
\end{equation}}
\argument{
 \lref{ideal-levels}; \lref{auxiliary-level-estimates}; \lref{ideal-coefficients}; \lref{ideal-state};
 \lref{ideal-fields}; \lref{seed-product-law}; \lref{root-seeds}; \lref{root-independence};
 \lref{state-measurability}; \lref{weighted-state-moment};
 \lref{positive-time-fields}; \lref{explicit-state-address-law}; \lref{explicit-angle-law}; \lref{coefficient-input-bound}; \lref{conditional-coefficient-bound};
 the fact that for all $j\in\hsset{1,2,\ldots,\nu_n}$, $s\in\hsopenclosed{0,\sqrt T}$, $x,y\in\R^d$ it holds that
 $\hsparen{\mathbf B_{j-1}^{\hsparen{1,2},2}\hsparen{s,x,y}}_*\hsparen{\Prob}
 =\hsparen{\mathbf B_{j-1}^{\hsparen{1},2}\hsparen{s,x,y}}_*\hsparen{\Prob}$ and $\mathbf B_{j-1}^{\hsparen{1},2}\hsparen{s,x,0}=0$;
 the fact that for all $j\in\hsset{1,2,\ldots,\nu_n}$, $\tau\in\hsopenclosed{0,\sqrt T}$, $x\in\R^d$,
 $A\in\mathscr F_{\hsparen{1,2}}$, $D\in\sigma\hsparen{X_d^{\hsparen{1}}\hsparen{\tau,x},\mathbf C_j^{\hsparen{1}}\hsparen{\tau,x}}$
 it holds that $\Prob\hsparen{A\cap D}=\Prob\hsparen{A}\Prob\hsparen{D}$;
 the fact that for all $j\in\hsset{1,2,\ldots,\nu_n}$ it holds that $2-\frac{j}{8\nu_n}\le2-\frac{j-1}{8\nu_n}$;
 H\"older's inequality; Dynkin's $\pi$-$\lambda$ theorem; Fubini's theorem;
}{that for all $j\in\hsset{1,2,\ldots,\nu_n}$, $\tau\in\hsopenclosed{0,\sqrt T}$, $x\in\R^d$
with $\eta_{j-1}\le e^{-\Lambda_9 T}\Lambda_{10}$ it holds $\Prob$-a.s.\ that
\begin{equation}\llabel{conditional-mark-bound}
 \begin{aligned}
 &\hsparen[\bigg]{\E\hsbrackets[\Big]{\hsabs{\mathbf B_{j-1}^{\hsparen{1,2},2}\hsparen{X_d^{\hsparen{1}}\hsparen{\tau,x},
 \mathbf B_j^{\hsparen{1},0}\hsparen{\tau,x,0}}}^{2-j/\hsparen{8\nu_n}}\Bigm| X_d^{\hsparen{1}}\hsparen{\tau,x},\mathbf C_j^{\hsparen{1}}\hsparen{\tau,x}}}^{8\nu_n/\hsparen{16\nu_n-j}}\\
 &\quad\le\eta_{j-1}e^{\Lambda_9\tau^2\hsparen{\alpha^{\hsparen{1}}}^2}\hsabs{\mathbf B_j^{\hsparen{1},0}\hsparen{\tau,x,0}}\dott
 \end{aligned}
\end{equation}}
\argument{
 \lref{ideal-fields}; \lref{conditional-coefficient-bound}; \lref{conditional-mark-bound};
 the fact that for all $j\in\hsset{1,2,\ldots,\nu_n}$ it holds that $1<2-\frac{j}{8\nu_n}<2-\frac{j-1}{8\nu_n}\le2$;
 the tower property of conditional expectation; conditional Minkowski's inequality; conditional H\"older's inequality;
}{that for all $j\in\hsset{1,2,\ldots,\nu_n}$,
$\tau\in\hsopenclosed{0,\sqrt T}$, $x\in\R^d$ with
$\eta_{j-1}\le e^{-\Lambda_9 T}\Lambda_{10}$ it holds $\Prob$-a.s.\ that
\begin{equation}\llabel{conditional-recursion-term}
 \begin{split}
 &\hsparen[\bigg]{\E\hsbrackets[\Big]{\hsabs[\big]{\tau\alpha^{\hsparen{1}}\mathbf B_j^{\hsparen{1},-1}\hsparen{\tau,x,0}
 +\mathbf B_{j-1}^{\hsparen{1,2},2}\hsparen{X_d^{\hsparen{1}}\hsparen{\tau,x},\mathbf B_j^{\hsparen{1},0}\hsparen{\tau,x,0}}}^{2-j/\hsparen{8\nu_n}}
 \Bigm|X_d^{\hsparen{1}}\hsparen{\tau,x}}}^{8\nu_n/\hsparen{16\nu_n-j}}\\
 &\quad\le\Lambda_7\hsparen{\tau\alpha^{\hsparen{1}}+\eta_{j-1}e^{\Lambda_9\tau^2\hsparen{\alpha^{\hsparen{1}}}^2}}\dott
 \end{split}
\end{equation}}
We claim that for all $j\in\hsset{0,1,\ldots,\nu_n}$ it holds that
\begin{equation}\llabel{uniform-state-moment}
 \eta_j\le e^{-\Lambda_9 T}\Lambda_{10}.
\end{equation}
We now prove \lref{uniform-state-moment} by induction on $j\in\hsset{0,1,\ldots,\nu_n}$.
For the base case $j=0$:
\startnewargseq
\argument{
 \lref{ideal-initial-values}; \lref{ideal-fields}; \lref{weighted-state-moment};
}{that
\begin{equation}\llabel{weighted-state-base}
 \eta_0=0\le e^{-\Lambda_9 T}\Lambda_{10}\dott
\end{equation}}
This proves \lref{uniform-state-moment} in the base case $j=0$.
For the induction step we assume that there exists $\ell\in\hsset{0,1,\ldots,\nu_n-1}$ which satisfies that
\begin{equation}\llabel{weighted-state-hypothesis}
 \eta_\ell\le e^{-\Lambda_9 T}\Lambda_{10}.
\end{equation}
\startnewargseq
\argument{
 \cref{set:cost:explicit.eq:cost:scheme:angles}; \lref{ideal-state}; \lref{ideal-fields}; \lref{seed-product-law}; \lref{position-measurability};
 \lref{heat-fields-zero}; \lref{explicit-heat-fields}; \lref{explicit-angle-law}; \lref{explicit-heat-moments};
 \lref{arcsine-weights}; \lref{arcsine-moment}; \lref{conditional-recursion-term}; \lref{weighted-state-hypothesis};
 the assumption that $\nu_n\ge\hsparen{144\Lambda_{11}/\Lambda_6}^{20}$;
 the fact that $\alpha^{\hsparen{1}}\beta^{\hsparen{1}}\le1/2$,
 $\Prob\hsparen{\beta^{\hsparen{1}}>0}=1$, and
 $\hsparen{\alpha^{\hsparen{1}},\xi_d^{\hsparen{1,1}}}_*\hsparen{\Prob}
 =\hsparen{\alpha^{\hsparen{1}}}_*\hsparen{\Prob}\otimes\hsparen{\xi_d^{\hsparen{1,1}}}_*\hsparen{\Prob}$;
 the fact that for all $y\in\R^d$ it holds that
 $\LpNorm{\hsinner{y,\xi_d^{\hsparen{1,1}}}}_{L^2\hsparen{\Prob;\R}}=\hsabs{y}$;
 the fact that for all $v\in\hsclosedopen{0,\infty}$ it holds that $ve^{-\Lambda_9 v}\le\hsparen{\mathrm e \Lambda_9}^{-1}$;
 the tower property of conditional expectation; Minkowski's inequality; H\"older's inequality;
}{that for all $\tau\in\hsopenclosed{0,\sqrt T}$, $x,y\in\R^d$ it holds that
\begin{equation}\llabel{weighted-state-components}
 e^{-\Lambda_9\tau^2}\LpNorm{\mathbf B_{\ell+1}^{\hsparen{1}}\hsparen{\tau,x,0}}_{L^{2-\hsparen{\ell+1}/\hsparen{8\nu_n}}\hsparen{\Prob;\R^{d+1}}}
 \le\Lambda_4+\frac{\pi \Lambda_7}{2\mathrm e \Lambda_9}+\frac{\pi \Lambda_7\eta_\ell}{\hsparen{2\mathrm e \Lambda_9}^{1/2}}
\end{equation}
\begin{equation}\llabel{weighted-direction-bound}
 \text{and}\qquad e^{-\Lambda_9\tau^2}\LpNorm{\mathbf B_{\ell+1}^{\hsparen{1},2}\hsparen{\tau,x,y}}_{L^{2-\hsparen{\ell+1}/\hsparen{8\nu_n}}\hsparen{\Prob;\R^{d+1}}}
 \le\frac{\hsabs{y}}{\sqrt2}\hsbrackets[\Bigg]{\Lambda_4+\frac{\pi \Lambda_7}{\mathrm e \Lambda_9}
 +\sqrt3\,\pi \Lambda_7\eta_\ell\hsparen[\bigg]{\frac{T}{\Lambda_9}}^{1/4}}\dott
\end{equation}}
\argument{
 \lref{weight-bound}; \lref{weighted-state-moment}; \lref{weighted-state-hypothesis}; \lref{weighted-state-components}; \lref{weighted-direction-bound};
 the fact that $\Lambda_{10}=2e^{\Lambda_9 T}\hsparen{\Lambda_4+\hsbrackets{\sqrt2\mathrm e \Lambda_9}^{-1}\pi \Lambda_7}$;
}{that
\begin{equation}\llabel{weighted-state-step}
 \begin{aligned}
 \eta_{\ell+1}&\le\Lambda_4+\frac{\pi \Lambda_7}{\sqrt2\,\mathrm e \Lambda_9}
 +\pi \Lambda_7\eta_\ell\max\hsset[\Bigg]{\hsparen{2\mathrm e \Lambda_9}^{-1/2},
 \hsparen[\bigg]{\frac32}^{1/2}\hsparen[\bigg]{\frac{T}{\Lambda_9}}^{1/4}}\\
 &\le\frac12\hsparen{e^{-\Lambda_9 T}\Lambda_{10}+\eta_\ell}\le e^{-\Lambda_9 T}\Lambda_{10}\dott
 \end{aligned}
\end{equation}}
\argument{\lref{weighted-state-base}; \lref{weighted-state-step}; induction;
}{\lref{uniform-state-moment}\dott}

\startnewargseq
\argument{\lref{coefficient-input-bound}; \lref{conditional-coefficient-bound}; \lref{uniform-state-moment};
 the tower property of conditional expectation;
}{that for all $j\in\hsset{1,2,\ldots,\nu_n}$
it holds that
\begin{equation}\llabel{coefficient-moment-bound}
 \sup_{\tau\in\hsopenclosed{0,\sqrt T},\,x\in\R^d}
 \LpNorm{\mathbf{C}_j^{\hsparen{1}}\hsparen{\tau,x}}_{L^{2-j/\hsparen{8\nu_n}}\hsparen{\Prob;\R^{2d+1}}}\le2\Lambda_6=\Lambda_7\dott
\end{equation}}
We claim that for all $j\in\hsset{0,1,\ldots,\nu_n}$, $t\in\hsopenclosed{0,T}$, $x,y\in\R^d$, $\vartheta\in\Theta$
it holds that
\begin{equation}\llabel{explicit-mean-claim}
 \hsparen{\E\hsbrackets{Y_j^\vartheta\hsparen{t,x}},\E\hsbrackets{Z_j^\vartheta\hsparen{t,x,y}}}
 =\hsparen[\Big]{\hsparen{v_j,\grad[x]{v_j}}\hsparen{t,x},
 \sqrt t\,\hsparen[\big]{\mathbb{D}_y\hsbrackets{\hsparen{v_j,\grad[x]{v_j}}\hsparen{t,\cdot}}}\hsparen{x}}.
\end{equation}
We now prove \lref{explicit-mean-claim} by induction on $j\in\hsset{0,1,\ldots,\nu_n}$.
For the base case $j=0$:
\startnewargseq
\argument{
 \lref{ideal-initial-values}; \lref{scalar-picard}; \lref{positive-time-fields};
}{that for all $t\in\hsopenclosed{0,T}$, $x,y\in\R^d$, $\vartheta\in\Theta$ it holds that
\begin{equation}\llabel{explicit-mean-base}
 \hsparen{\E\hsbrackets{Y_0^\vartheta\hsparen{t,x}},\E\hsbrackets{Z_0^\vartheta\hsparen{t,x,y}}}
 =\hsparen{0,0}
 =\hsparen[\Big]{\hsparen{v_0,\grad[x]{v_0}}\hsparen{t,x},
 \sqrt t\,\hsparen[\big]{\mathbb{D}_y\hsbrackets{\hsparen{v_0,\grad[x]{v_0}}\hsparen{t,\cdot}}}\hsparen{x}}\dott
\end{equation}}
This proves \lref{explicit-mean-claim} in the base case $j=0$.
For the induction step we assume that there exists $k\in\hsset{0,1,\ldots,\nu_n-1}$ which satisfies for all
$s\in\hsopenclosed{0,T}$, $x,y\in\R^d$, $\eta\in\Theta$ that
\begin{equation}\llabel{explicit-mean-hypothesis}
 \hsparen{\E\hsbrackets{Y_k^\eta\hsparen{s,x}},\E\hsbrackets{Z_k^\eta\hsparen{s,x,y}}}
 =\hsparen[\Big]{\hsparen{v_k,\grad[x]{v_k}}\hsparen{s,x},
 \sqrt s\,\hsparen[\big]{\mathbb{D}_y\hsbrackets{\hsparen{v_k,\grad[x]{v_k}}\hsparen{s,\cdot}}}\hsparen{x}}.
\end{equation}
We claim that for all $t\in\hsopenclosed{0,T}$, $x,y\in\R^d$, $\vartheta\in\Theta$ it holds that
\begin{equation}\llabel{explicit-mean-step}
 \hsparen{\E\hsbrackets{Y_{k+1}^\vartheta\hsparen{t,x}},\E\hsbrackets{Z_{k+1}^\vartheta\hsparen{t,x,y}}}
 =\hsparen[\Big]{\hsparen{v_{k+1},\grad[x]{v_{k+1}}}\hsparen{t,x},
 \sqrt t\,\hsparen[\big]{\mathbb{D}_y\hsbrackets{\hsparen{v_{k+1},\grad[x]{v_{k+1}}}\hsparen{t,\cdot}}}\hsparen{x}}.
\end{equation}
In the following let $t\in\hsopenclosed{0,T}$, $x,y\in\R^d$, $\vartheta\in\Theta$,
let $\mathbf b\colon\Omega\to\R^d$ and $\mathbf c\colon\Omega\to\R^{d+1}$ satisfy
$\hsparen{\mathbf b,\mathbf c}=\mathbf C_{k+1}^\vartheta\hsparen{\sqrt t,x}$,
let $\mathfrak v_1\colon\hsbrackets{0,T}\times\R^d\to\R^d$ and $\mathfrak v_2\colon\hsbrackets{0,T}\times\R^d\to\R^{d+1}$ satisfy for all $s\in\hsbrackets{0,T}$, $p\in\R^d$ that
\begin{equation}\llabel{explicit-mean-coefficients}
 \hsparen{\mathfrak v_1\hsparen{s,p},\mathfrak v_2\hsparen{s,p}}=H\hsparen{v_k\hsparen{s,p},\hsparen{\grad[x]{v_k}}\hsparen{s,p}},
\end{equation}
and let $\mathbf{Q}\colon\Omega\to\R^{d+1}$ satisfy
\begin{equation}\llabel{explicit-local-source}
 \mathbf{Q}=\sqrt t\,\alpha^\vartheta\mathbf c+Z_k^{\vartheta\mathbin{\tupleconcat}\hsparen{2}}
 \hsparen[\big]{t\hsparen{\alpha^\vartheta}^2,x+\sqrt{2t}\,\beta^\vartheta\xi_d^{\hsparen{1}\mathbin{\tupleconcat}\vartheta},\mathbf b}\ifnocf.
\end{equation}
\cfload[.]
\startnewargseq
\argument{
 \cref{set:cost:explicit.eq:cost:scheme:clamp}; \lref{mean-coefficient};
 \lref{smoothed-derivatives}; \lref{picard-derivatives}; \lref{picard-clamp-radius}; \lref{explicit-mean-coefficients};
 the chain rule; Schwarz's theorem;
}{that for all $s\in\hsbrackets{0,T}$, $p\in\R^d$ it holds that
\begin{equation}\llabel{explicit-flux}
 \hsparen[\big]{\mathbb{D}_{\mathfrak v_1\hsparen{s,p}}\hsbrackets{\hsparen{v_k,\grad[x]{v_k}}\hsparen{s,\cdot}}}\hsparen{p}+\mathfrak v_2\hsparen{s,p}
 =\hsparen[\big]{\mathbf f\hsparen{v_k,\grad[x]{v_k}},
 \grad[x]{\hsbrackets{\mathbf f\hsparen{v_k,\grad[x]{v_k}}}}}\hsparen{s,p}\dott
\end{equation}}
\argument{
 \cref{set:cost:explicit.eq:cost:scheme:angles}; \lref{ideal-fields}; \lref{position-measurability};
 \lref{positive-time-fields}; \lref{explicit-address-law}; \lref{explicit-angle-law};
 \lref{conditional-coefficient-mean}; \lref{conditional-coefficient-bound}; \lref{uniform-state-moment}; \lref{coefficient-moment-bound};
 \lref{explicit-mean-hypothesis};
 \lref{explicit-mean-coefficients};
 the assumption that $\nu_n\ge\hsparen{144\Lambda_{11}/\Lambda_6}^{20}$;
 the fact that $\Prob\hsparen{0<\alpha^\vartheta<1}=1$;
}{that
\begin{equation}\llabel{explicit-conditioned-pair}
 \Prob\hsparen[\Big]{\E\hsbrackets{\hsparen{\mathbf b,\mathbf c}\mid X_d^\vartheta\hsparen{\sqrt t,x}}
 =\hsparen{\mathfrak v_1,\mathfrak v_2}\hsparen[\big]{t\hsparen{\alpha^\vartheta}^2,
 x+\sqrt{2t}\,\beta^\vartheta\xi_d^{\hsparen{1}\mathbin{\tupleconcat}\vartheta}}}=1
\end{equation}
\begin{equation}\llabel{explicit-conditioned-moment}
 \text{and}\qquad \Prob\hsparen[\Big]{\hsparen[\Big]{\E\hsbrackets{\hsabs{\hsparen{\mathbf b,\mathbf c}}^{2-\hsparen{k+1}/\hsparen{8\nu_n}}
 \mid X_d^\vartheta\hsparen{\sqrt t,x}}}^{8\nu_n/\hsparen{16\nu_n-k-1}}\le\Lambda_7}=1\dott
\end{equation}}
\argument{
 \lref{ideal-state}; \lref{seed-product-law}; \lref{root-seeds}; \lref{root-independence};
 \lref{state-measurability}; \lref{weighted-state-moment};
 \lref{positive-time-fields}; \lref{explicit-state-address-law}; \lref{uniform-state-moment};
 \lref{explicit-mean-hypothesis};
 \lref{explicit-local-source}; \lref{explicit-flux}; \lref{explicit-conditioned-pair}; \lref{explicit-conditioned-moment};
 the fact that for all $A\in\mathscr F_{\vartheta\mathbin{\tupleconcat}\hsparen{2}}$, $D\in\sigma\hsparen{X_d^\vartheta\hsparen{\sqrt t,x},\mathbf b,\mathbf c}$
 it holds that $\Prob\hsparen{A\cap D}=\Prob\hsparen{A}\Prob\hsparen{D}$;
 the fact that for all $s\in\hsopenclosed{0,T}$, $p\in\R^d$, $\omega\in\Omega$ it holds that $\R^d\ni a\mapsto Z_k^{\vartheta\mathbin{\tupleconcat}\hsparen{2}}\hsparen{s,p,a,\omega}\in\R^{d+1}$ is linear;
 the fact that for all $s\in\hsopenclosed{0,T}$, $p\in\R^d$ it holds that
 $\R^d\ni a\mapsto\hsparen[\big]{\mathbb{D}_a\hsbrackets{\hsparen{v_k,\grad[x]{v_k}}\hsparen{s,\cdot}}}\hsparen{p}\in\R^{d+1}$ is linear;
 conditional H\"older's inequality; Fubini's theorem; the tower property of conditional expectation;
}{that it holds $\Prob$-a.s.\ that
\begin{equation}\llabel{explicit-source-integrability}
 \E\hsbrackets{\hsabs{\mathbf{Q}}\mid X_d^\vartheta\hsparen{\sqrt t,x}}
 \le\Lambda_7\hsparen{\sqrt T+\Lambda_{10}}
\end{equation}
and
\begin{equation}\llabel{explicit-source-mean}
 \begin{split}
 \E\hsbrackets{\mathbf{Q}\mid X_d^\vartheta\hsparen{\sqrt t,x}}
 &=\sqrt t\,\alpha^\vartheta\hsparen[\big]{\mathbf f\hsparen{v_k,\grad[x]{v_k}},
 \grad[x]{\hsbrackets{\mathbf f\hsparen{v_k,\grad[x]{v_k}}}}}
 \hsparen[\big]{t\hsparen{\alpha^\vartheta}^2,x+\sqrt{2t}\,\beta^\vartheta\xi_d^{\hsparen{1}\mathbin{\tupleconcat}\vartheta}}\dott
 \end{split}
\end{equation}}
\argument{
 \cref{set:cost:explicit.seed-marginals}; \lref{position-measurability}; \lref{explicit-angle-law}; \lref{explicit-source-integrability};
 the fact that $\sigma\hsparen{\alpha^\vartheta,\beta^\vartheta\xi_d^{\hsparen{1}\mathbin{\tupleconcat}\vartheta}}
 =\sigma\hsparen{X_d^\vartheta\hsparen{\sqrt t,x}}$ and $\Prob\hsparen{\beta^\vartheta>0}=1$;
 the fact that $\E\hsbrackets{\hsabs{\hsinner{y,\xi_d^{\hsparen{1}\mathbin{\tupleconcat}\vartheta}}}^2}=\hsabs{y}^2$;
 the tower property of conditional expectation; the Cauchy--Schwarz inequality;
}{that
\begin{equation}\llabel{weighted-source-integrability}
 \E\hsbrackets[\Big]{\hsparen[\big]{\sqrt t\,\beta^\vartheta+\hsabs{\hsinner{y,\xi_d^{\hsparen{1}\mathbin{\tupleconcat}\vartheta}}}}\hsabs{\mathbf{Q}}}
 \le\hsparen{\sqrt t+\hsabs{y}}\Lambda_7\hsparen{\sqrt T+\Lambda_{10}}\dott
\end{equation}}
\argument{
 \cref{set:cost:explicit.seed-marginals}; \cref{set:cost:explicit.eq:cost:scheme:angles};
 \lref{seed-product-law}; \lref{explicit-angle-law}; \lref{explicit-vector-picard};
 \lref{explicit-source-mean}; \lref{weighted-source-integrability};
 the fact that $\hsparen{t\hsparen{\alpha^\vartheta}^2,\xi_d^{\hsparen{1}\mathbin{\tupleconcat}\vartheta}}_*\hsparen{\Prob}
 =\hsparen{t\hsparen{\alpha^\vartheta}^2}_*\hsparen{\Prob}\otimes\hsparen{\xi_d^{\hsparen{1}\mathbin{\tupleconcat}\vartheta}}_*\hsparen{\Prob}$;
 the fact that $\sqrt t\,\beta^\vartheta=\sqrt{t-t\hsparen{\alpha^\vartheta}^2}$ and $\Prob\hsparen{0<\alpha^\vartheta<1}=1$;
 the fact that for all $A\in\mathcal B\hsparen{\hsparen{0,t}}$ it holds that
 $\hsparen{\hsparen{t\hsparen{\alpha^\vartheta}^2}_*\hsparen{\Prob}}\hsparen{A}
 =\int_A\hsparen{\pi\sqrt{s\hsparen{t-s}}}^{-1}\dd s$;
 \cref{lem:analytic:heat-h.gaussian,lem:analytic:heat-h.score} in \cref{lem:analytic:heat-h}
 (applied for every $s\in\hsparen{0,t}$, $i\in\hsset{1,2,\ldots,d+1}$ with
 $\hsparen{\Omega,\mathcal F,\Prob}\curvearrowleft\hsparen{\Omega,\mathcal F,\Prob}$, $d\curvearrowleft d$, $T\curvearrowleft T$, $G\curvearrowleft\xi_d^{\hsparen{1}\mathbin{\tupleconcat}\vartheta}$,
 $h\curvearrowleft\hsparen[\big]{\R^d\ni p\mapsto
 \coord{\hsparen[\big]{\mathbf f\hsparen{v_k,\grad[x]{v_k}},
 \grad[x]{\hsbrackets{\mathbf f\hsparen{v_k,\grad[x]{v_k}}}}}\hsparen{s,p}}{i}\in\R}$,
 $k\curvearrowleft0$, $m\curvearrowleft0$, $t\curvearrowleft t-s$, $x\curvearrowleft x$, $y\curvearrowleft y$
 in the notation of \cref{lem:analytic:heat-h});
 Fubini's theorem; the tower property of conditional expectation;
}{that
\begin{equation}
 \pi\sqrt t\,\E\hsbrackets{\beta^\vartheta\mathbf{Q}}
 =\int_0^t\hsparen[\Big]{\heatP_{t-s}\hsparen[\big]{\mathbf f\hsparen{v_k,\grad[x]{v_k}},
 \grad[x]{\hsbrackets{\mathbf f\hsparen{v_k,\grad[x]{v_k}}}}}\hsparen{s,\cdot}}\hsparen{x}\dd s\llabel{explicit-state-source-integral}
\end{equation}
\begin{equation}
 \text{and}\qquad
 \frac{\pi}{\sqrt 2}\E\hsbrackets{\hsinner{y,\xi_d^{\hsparen{1}\mathbin{\tupleconcat}\vartheta}}\mathbf{Q}}
 =\int_0^t\hsparen[\Big]{\mathbb{D}_y\heatP_{t-s}\hsparen[\big]{\mathbf f\hsparen{v_k,\grad[x]{v_k}},
 \grad[x]{\hsbrackets{\mathbf f\hsparen{v_k,\grad[x]{v_k}}}}}\hsparen{s,\cdot}}\hsparen{x}\dd s\dott\llabel{explicit-mark-source-integral}
\end{equation}}
\argument{
 \lref{ideal-state}; \lref{ideal-fields}; \lref{smoothed-derivatives}; \lref{picard-derivatives};
 \lref{heat-fields-zero}; \lref{explicit-heat-fields}; \lref{positive-time-fields}; \lref{explicit-angle-law};
 \lref{explicit-heat-expectations}; \lref{explicit-vector-picard}; \lref{explicit-local-source}; \lref{explicit-state-source-integral}; \lref{explicit-mark-source-integral};
 Fubini's theorem; the dominated convergence theorem;
 the fact that $\hsparen{t,x,y,\vartheta}\in\hsopenclosed{0,T}\times\R^d\times\R^d\times\Theta$ is arbitrary;
}{\lref{explicit-mean-step}\dott}

\startnewargseq
\argument{\lref{explicit-mean-base}; \lref{explicit-mean-step}; induction;
}{\lref{explicit-mean-claim}\dott}

\startnewargseq
\argument{\lref{ideal-fields}; \lref{weighted-state-moment}; \lref{positive-time-fields}; \lref{uniform-state-moment}; \lref{explicit-mean-claim}; the fact that $2-\frac{\nu_n}{8\nu_n}=15/8$;
}{\lref{eq:explicit:root-mean}\dott}

\startnewargseq
\argument{
 \lref{ideal-law};
 the fact that $0<1-\hsbrackets{32\nu_n}^{-1}<1$;
 the fact that for all $\ell\in\N_0$ it holds that $2^\ell+\hsfloor{2^{\ell-1}}\le3\hsparen{2^\ell}/2$;
}{that for all $i\in\N$, $\theta\in\Theta$ it holds that
\begin{equation}\llabel{level-expectation}
 \E\hsbrackets{2^{\mathbf L_i^\theta}}
 =\frac{32\nu_n+1}{64\nu_n}\sum_{\ell=0}^\infty
 \hsparen[\bigg]{\frac{32\nu_n-1}{32\nu_n}}^\ell=\frac{32\nu_n+1}{2}\le\frac{33\nu_n}{2}
\end{equation}
\begin{equation}\llabel{level-size}
 \text{and}\qquad
 \E\hsbrackets{2^{\mathbf L_i^\theta}+\hsfloor{2^{\mathbf L_i^\theta-1}}}
 \le\frac{99\nu_n}{4}\dott
\end{equation}}
\argument{
 \lref{ideal-levels}; \lref{ideal-initial-values}; \lref{ideal-charge}; \lref{seed-product-law}; \lref{root-seeds};
 \lref{state-measurability}; \lref{joint-address-law};
 \lref{level-factorization}; \lref{level-expectation}; \lref{level-size};
 the fact that for all $j,h\in\N_0$, $s\in\hsset{2,3}$, $a,i\in\N$, $\theta\in\Theta$
 with $j<\nu_n$ it holds that
 $\E\hsbrackets{\mathbf1_{\hsset{h}}\hsparen{\mathbf L_i^{\theta\mathbin{\tupleconcat}\hsparen{1}}}
 \mathbf W_j^{\theta\mathbin{\tupleconcat}\hsparen{1,s,i,1,a}}}
 =\Prob\hsparen{\mathbf L_i^{\theta\mathbin{\tupleconcat}\hsparen{1}}=h}\E\hsbrackets{\mathbf W_j^{\hsparen{1}}}$;
 Tonelli's theorem;
 the fact that $\hsceil{\hsparen{\nu_n}^{5/4}}\le2\hsparen{\nu_n}^{5/4}$;
}{that for all $j\in\N\cap\hsbrackets{1,\nu_n}$, $\theta\in\Theta$ it holds that $\E\hsbrackets{\mathbf W_0^{\hsparen{1}}}=0$ and
\begin{equation}\llabel{expected-charge-recursion}
 \begin{aligned}
 &\E\hsbrackets{\mathbf W_j^\theta}=\E\hsbrackets{\mathbf W_j^{\hsparen{1}}}
 =1+\E\hsbrackets{\mathbf W_{j-1}^{\hsparen{1}}}
 +8\hsceil{\hsparen{\nu_n}^{5/4}}\E\hsbrackets{2^{\mathbf L_1^{\hsparen{1}}}}+\hsceil{\hsparen{\nu_n}^{5/4}}\E\hsbrackets[\big]{2^{\mathbf L_1^{\hsparen{1}}}+\hsfloor{2^{\mathbf L_1^{\hsparen{1}}-1}}}
 \E\hsbrackets{\mathbf W_{j-1}^{\hsparen{1}}}\\
 &\le1+264\hsparen{\nu_n}^{9/4}
 +\hsparen[\bigg]{1+\frac{99}{2}\hsparen{\nu_n}^{9/4}}\E\hsbrackets{\mathbf W_{j-1}^{\hsparen{1}}}\le265\hsparen{\nu_n}^{9/4}+51\hsparen{\nu_n}^{9/4}\E\hsbrackets{\mathbf W_{j-1}^{\hsparen{1}}}\dott
 \end{aligned}
\end{equation}}
We claim that for all $j\in\hsset{0,1,\ldots,\nu_n}$ it holds that
\begin{equation}\llabel{expected-charge-sum}
 \E\hsbrackets{\mathbf W_j^{\hsparen{1}}}\le265\hsparen{\nu_n}^{9/4}\sum_{a=1}^j\hsparen{51\hsparen{\nu_n}^{9/4}}^{j-a}.
\end{equation}
We now prove \lref{expected-charge-sum} by induction on $j\in\hsset{0,1,\ldots,\nu_n}$.
For the base case $j=0$:
\startnewargseq
\argument{\lref{expected-charge-recursion};}{that
\begin{equation}\llabel{expected-charge-base}
 \E\hsbrackets{\mathbf W_0^{\hsparen{1}}}=0=265\hsparen{\nu_n}^{9/4}\sum_{a=1}^0\hsparen{51\hsparen{\nu_n}^{9/4}}^{-a}\dott
\end{equation}}
This proves \lref{expected-charge-sum} in the base case $j=0$.
For the induction step we assume that there exists $\ell\in\hsset{0,1,\ldots,\nu_n-1}$ which satisfies that
\begin{equation}\llabel{expected-charge-hypothesis}
 \E\hsbrackets{\mathbf W_\ell^{\hsparen{1}}}\le265\hsparen{\nu_n}^{9/4}\sum_{a=1}^\ell\hsparen{51\hsparen{\nu_n}^{9/4}}^{\ell-a}.
\end{equation}
\startnewargseq
\argument{\lref{expected-charge-recursion}; \lref{expected-charge-hypothesis};}{that
\begin{equation}\llabel{expected-charge-step}
 \E\hsbrackets{\mathbf W_{\ell+1}^{\hsparen{1}}}
 \le265\hsparen{\nu_n}^{9/4}\hsparen[\bigg]{1+\sum_{a=1}^\ell\hsparen{51\hsparen{\nu_n}^{9/4}}^{\ell+1-a}}
 =265\hsparen{\nu_n}^{9/4}\sum_{a=1}^{\ell+1}\hsparen{51\hsparen{\nu_n}^{9/4}}^{\ell+1-a}\dott
\end{equation}}
\argument{\lref{expected-charge-base}; \lref{expected-charge-step}; induction;}{\lref{expected-charge-sum}\dott}

\startnewargseq
\argument{
 \lref{expected-charge-sum};
 the fact that $265\hsparen{\nu_n}^{9/4}\le6\hsparen{51\hsparen{\nu_n}^{9/4}-1}$;
}{that for all $j\in\N\cap\hsbrackets{1,\nu_n}$ it holds that
\begin{equation}\llabel{eq:explicit:structural-expectation}
 \E\hsbrackets{\mathbf W_j^{\hsparen{1}}}\le265\hsparen{\nu_n}^{9/4}\sum_{a=0}^{j-1}\hsparen{51\hsparen{\nu_n}^{9/4}}^a
 \le6\hsparen{51\hsparen{\nu_n}^{9/4}}^j\dott
\end{equation}}
\argument{
 \lref{block-abort}; \lref{block-measurability}; \lref{expected-charge-recursion};
 \lref{eq:explicit:structural-expectation};
 the fact that $\hsceil{n^{9/8}}\le2n^{9/8}$ and $\hsceil{n^{17/5}}\ge n^{17/5}$;
 Markov's inequality;
}{that for all $\mu\in\N$ it holds that
\begin{equation}\llabel{abort-bound}
 \Prob\hsparen{E_\mu}\le\frac{\hsceil{n^{9/8}}\E\hsbrackets{\mathbf W_{\nu_n}^{\hsparen{1}}}}{\hsceil{n^{17/5}}}
 \le\frac{12\hsparen{51\hsparen{\nu_n}^{9/4}}^{\nu_n}}{n^{91/40}}\dott
\end{equation}}
\startnewargseq
\argument{
 \cref{def:cost:register.register-arithmetic}; \cref{def:cost:register.register-transition};
 \cref{set:cost:explicit.eq:cost:scheme:cutoff}; \cref{set:cost:explicit.eq:cost:scheme:clamp};
 \cref{set:cost:explicit.scalar-oracles}; \lref{admissible-evaluations}; \lref{unit-trace}; \lref{oracle-tag-count};
}{that
\begin{equation}\llabel{cutoff-work}
 \hsparen{\R^{d+1}\times\Omega\ni\hsparen{z,\omega}\mapsto\hsparen{\varphi_d\hsparen{z}}\in\R^1}
 \in\mathscr Q_{d,d+1,1}\hsparen{2d+1+2+2},
\end{equation}
\begin{equation}\llabel{nonlinearity-work}
 \hsparen{\R^{d+1}\times\Omega\ni\hsparen{z,\omega}\mapsto\hsparen{f_d\hsparen{z}}\in\R^1}
 \in\mathscr Q_{d,d+1,1}\hsparen{2d+5+8+2},
\end{equation}
\begin{equation}\llabel{cutoff-clamp-work}
 \text{and}\qquad
 \hsparen{\R^{d+1}\times\Omega\ni\hsparen{z,\omega}\mapsto\psi_d\hsparen{z}\in\R^{d+1}}
 \in\mathscr Q_{d,d+1,d+1}\hsparen{2d+1+3+\hsparen{d+1}}\dott
\end{equation}}
\argument{
 \cref{set:cost:explicit.eq:cost:scheme:observation};
}{that for all $m\in\N$, $g\in C\hsparen{\R^m,\R}$, $v,y\in\R^m$, $a,b\in\R$ with
$a=g\hsparen{v+\hsbrackets{n\hsparen{d+1}}^{-1}y}$ and $b=g\hsparen{v-\hsbrackets{n\hsparen{d+1}}^{-1}y}$ it holds that
\begin{equation}\llabel{paired-values}
 \Phi_{d,n,m}^g\hsparen{v,y}=\frac12\hsparen{a+b,n\hsparen{d+1}\hsparen{a-b}y}\dott
\end{equation}}
\argument{
 \cref{def:cost:register.register-instructions}; \cref{def:cost:register.register-transition};
 \cref{set:cost:explicit.scalar-oracles}; \lref{admissible-evaluations}; \lref{unit-trace}; \lref{oracle-tag-count};
 \lref{cutoff-work}; \lref{nonlinearity-work}; \lref{cutoff-clamp-work}; \lref{paired-values};
}{that for all $m\in\N$, $g\in C\hsparen{\R^m,\R}$ with
$\hsparen{m,g}\in\hsset{\hsparen{d,u_d\hsparen{0,\cdot}},\hsparen{d+1,f_d}}$ it holds that
\begin{equation}\llabel{paired-value-work}
 \begin{aligned}
 &\hsparen{\R^{2m}\times\Omega\ni\hsparen{v,y,\omega}\mapsto\Phi_{d,n,m}^g\hsparen{v,y}\in\R^{m+1}}\\
 &\qquad\in\mathscr Q_{d,2m,m+1}\hsparen{3m+2\hsparen{2d+15}+4+m}
 \subseteq\mathscr Q_{d,2m,m+1}\hsparen{8d+38}\dott
 \end{aligned}
\end{equation}}
\argument{
 \cref{def:cost:register.register-transition};
 \cref{set:cost:explicit.eq:cost:scheme:paired-observation};
 \cref{set:cost:explicit.eq:cost:scheme:observations}; \cref{set:cost:explicit.eq:cost:scheme:coefficient-map};
 \cref{set:cost:explicit.scalar-oracles}; \lref{admissible-evaluations}; \lref{unit-trace}; \lref{oracle-tag-count}; \lref{cutoff-work}; \lref{nonlinearity-work}; \lref{cutoff-clamp-work}; \lref{paired-value-work};
 the fact that
 $3d+5+2d\hsbrackets{\hsparen{d+1}+\hsparen{8d+38}+\hsparen{2d-1}+1+d+\hsparen{2d+1}}+\hsparen{2d+1}
 =28d^2+85d+6\le64\hsparen{d+1}^2$;
}{that for all $\theta\in\Theta$ it holds that
\begin{equation}\llabel{observation-work}
 \mathcal A_{d,n}^\theta\in\mathscr Q_{d,d,d+1}\hsparen{64\hsparen{d+1}^2}
 \qquad\text{and}\qquad
 \mathcal H_{d,n}^\theta\in\mathscr Q_{d,d+1,2d+1}\hsparen{64\hsparen{d+1}^2}\dott
\end{equation}}
In the following for every $\theta\in\Theta$ let
$\mathfrak A^\theta=\hsparen{\coord{\mathfrak D_d}{\hsparen{4,2,1,\hsparen{4}\mathbin{\tupleconcat}\theta}},
\coord{\mathfrak D_d}{\hsparen{4,2,2,\hsparen{4}\mathbin{\tupleconcat}\theta}}}$
and let $\mathfrak t^\theta\colon\hsset{0,\hsparen{1,1},\hsparen{1,2}}\allowbreak\to\hsset{0}\cup\hsparen{\hsset{1}\times\mathcal I}$ satisfy
for all $i\in\hsset{1,2}$ that $\mathfrak t^\theta\hsparen{0}=0$ and
$\mathfrak t^\theta\hsparen{1,i}=\hsparen{1,\hsparen{4,2,i,\hsparen{4}\mathbin{\tupleconcat}\theta}}$
and for every $\theta\in\Theta$,
$\mathcal V=\hsparen{\Omega,\mathfrak A^\theta,m,h,2,K,\hsparen{i_1,i_2,\ldots,i_h}}\in\programspace\hsparen{\Omega,\mathfrak A^\theta,2}$
let $\Upsilon_{\mathcal V}^\theta\in\hsparen{\coord{\registermodel\hsparen{\Omega,\mathfrak D_d,m,h}}{1}}^h$
satisfy for all $j\in\N\cap\hsbrackets{1,h}$ that
\begin{equation}\llabel{angle-program-code}
 \coord{\Upsilon_{\mathcal V}^\theta}{j}=
 \begin{cases}
 i_j&\colon \coord{i_j}{1}\ne7\\
 \hsparen{7,\hsparen{4,2,\coord{i_j}{2},\hsparen{4}\mathbin{\tupleconcat}\theta},\coord{i_j}{3},\coord{i_j}{4},\coord{i_j}{5}}
 &\colon \coord{i_j}{1}=7
 \end{cases}
\end{equation}
and let $\mathcal Y_{\mathcal V}^\theta=\hsparen{\Omega,\mathfrak D_d,m,h,2,K,\Upsilon_{\mathcal V}^\theta}$ \cfload.
\startnewargseq
\argument{
 \cref{def:cost:register.register-instructions}; \cref{def:cost:register.register-transition};
 \cref{def:cost:register.register-programs}; \cref{def:cost:register.register-runs}; \cref{def:cost:register.register-input-runs};
 \lref{angle-program-code};
 the fact that for all $\theta\in\Theta$, $i\in\hsset{1,2}$ it holds that
 $\coord{\mathfrak A^\theta}{i}=\coord{\mathfrak D_d}{\hsparen{4,2,i,\hsparen{4}\mathbin{\tupleconcat}\theta}}$;
 the fact that for all $\theta\in\Theta$ it holds that $\mathfrak t^\theta$ is injective;
}{that for all $\theta\in\Theta$, $\mathcal V\in\programspace\hsparen{\Omega,\mathfrak A^\theta,2}$,
$z\in\R^{\coord{\mathcal V}{3}}$, $\omega\in\Omega$ it holds that $\mathcal Y_{\mathcal V}^\theta\in\programspace\hsparen{\Omega,\mathfrak D_d,2}$ and
\begin{equation}\llabel{angle-program-runs}
 \registerrun\hsparen{\mathcal Y_{\mathcal V}^\theta,z,\omega}
 =\hsset{\hsparen{\ell,p,v,\gamma,\mathfrak t^\theta\circ t}\colon
 \hsparen{\ell,p,v,\gamma,t}\in\registerrun\hsparen{\mathcal V,z,\omega}}\dott
\end{equation}}
\argument{
 \cref{set:cost:explicit.seed-marginals}; \cref{set:cost:explicit.eq:cost:scheme:angles};
 \cref{set:cost:explicit.oracle-inputs}; \cref{set:cost:explicit.scalar-oracles}; \lref{admissible-evaluations}; \lref{angle-program-code}; \lref{angle-program-runs};
 the fact that for all $\theta\in\Theta$, $\omega\in\Omega$ it holds that
 $\hsabs{\xi_2^{\hsparen{4}\mathbin{\tupleconcat}\theta}\hsparen{\omega}}^2>0$;
 the fact that for all $\theta\in\Theta$, $i\in\hsset{1,2}$, $\omega\in\Omega$ it holds that
 $\phi_{\hsparen{d,\hsparen{4,2,i,\hsparen{4}\mathbin{\tupleconcat}\theta}}}\hsparen{\omega,\varnothing}
 =\hsparen{\coord{\xi_2^{\hsparen{4}\mathbin{\tupleconcat}\theta}\hsparen{\omega}}{i}}$
 and $\coord{\coord{\mathfrak A^\theta}{i}}{5}\hsparen{\omega,\varnothing}=1$;
 \cref{lem:oracle:arcsine.work} in \cref{lem:oracle:arcsine}
 (applied for every $\theta\in\Theta$ with
 $\hsparen{\Omega,\mathcal F,\Prob}\curvearrowleft\hsparen{\Omega,\mathcal F,\Prob}$,
 $\mathcal D\curvearrowleft\mathfrak A^\theta$,
 $A\curvearrowleft\hsparen{\Omega\ni\omega\mapsto\coord{\xi_2^{\hsparen{4}\mathbin{\tupleconcat}\theta}\hsparen{\omega}}{1}\in\R}$,
 $B\curvearrowleft\hsparen{\Omega\ni\omega\mapsto\coord{\xi_2^{\hsparen{4}\mathbin{\tupleconcat}\theta}\hsparen{\omega}}{2}\in\R}$,
 $a\curvearrowleft\alpha^\theta$, $b\curvearrowleft\beta^\theta$ in the notation of \cref{lem:oracle:arcsine});
}{that for all $\theta\in\Theta$ it holds that
\begin{equation}\llabel{block-angle-work}
 \begin{aligned}
 &\hsparen{\hsclosedopen{0,\infty}\times\Omega\ni\hsparen{\tau,\omega}
 \mapsto\hsparen{\tau\alpha^\theta\hsparen{\omega},\tau\beta^\theta\hsparen{\omega}}\in\R^2}\\
 &\qquad\in\mathscr P_{d,1,2}\hsparen{\hsclosedopen{0,\infty},
 \hsparen{\hsclosedopen{0,\infty}\times\Omega\ni\hsparen{\tau,\omega}\mapsto20\in\hsclosedopen{0,\infty}}}\dott
 \end{aligned}
\end{equation}}
In the following for every $j\in\N_0$, $\theta\in\Theta$ let
$\mathscr R_j^\theta\colon\hsclosedopen{0,\infty}\times\R^d\times\R^d\times\hsset{0,1,\ldots,\hsceil{n^{17/5}}}\times\Omega\to\hsclosedopen{0,\infty}$ satisfy for all
$\tau\in\hsclosedopen{0,\infty}$, $x,y\in\R^d$, $r\in\hsset{0,1,\ldots,\hsceil{n^{17/5}}}$ that
\begin{equation}\llabel{state-budget}
 \mathscr R_j^\theta\hsparen{\tau,x,y,r}
 =128\hsparen{d+1}^2\min\hsset{r+1,\mathbf W_j^\theta}
\end{equation}
and for every $k\in\hsset{0,1}$ let
$\mathbb J_j^{\theta,k}\colon\hsclosedopen{0,\infty}\times\R^d\times\R^d\times\hsset{0,1,\ldots,\hsceil{n^{17/5}}}\times\Omega\to\R^{d+2}$ satisfy for all
$\tau\in\hsclosedopen{0,\infty}$, $x,y\in\R^d$, $r\in\hsset{0,1,\ldots,\hsceil{n^{17/5}}}$, $\omega\in\Omega$, $s\in\N_0\cup\hsset{-1}$
with $s=\max\hsset{-1,r-\mathbf W_j^\theta\hsparen{\omega}}$ that
\begin{equation}\llabel{state-evaluation}
 \mathbb J_j^{\theta,k}\hsparen{\tau,x,y,r,\omega}
 =\hsparen{s,\mathbf1_{\N_0}\hsparen{s}\mathbf B_j^{\theta,1+k}\hsparen{\tau,x,y,\omega}}\ifnocf.
\end{equation}
\cfload[.]
\startnewargseq
\argument{
 the fact that for all $a\in\N$ it holds that $2^{3+\max\hsset{0,a-1}}=2^{3+a}-2^{2+a}$;
}{that for all $\ell,s,t\in\N_0$, $r\in\N_0\cup\hsset{-1}$ it holds that
$\sum_{a=0}^\ell 2^{3+\max\hsset{0,a-1}}=2^{3+\ell}$, $\max\hsset{-1,\max\hsset{-1,r-s}-t}=\max\hsset{-1,r-s-t}$, and
\begin{equation}\llabel{block-test}
 r-\max\hsset{-1,r-s}=\min\hsset{r+1,s}\dott
\end{equation}}
\argument{
 \lref{block-test};
}{that for all $m\in\N$, $r\in\N_0$, $w=\hsparen{w_1,\ldots,w_m}\in\hsparen{\N_0}^m$,
 $z=\hsparen{z_0,\ldots,z_m}\in\hsparen{\N_0\cup\hsset{-1}}^{m+1}$, $i\in\N\cap\hsbrackets{1,m}$
 with $z_0=r$ and $\forall\,k\in\N\cap\hsbrackets{1,m}\colon z_k=\max\hsset[\big]{-1,r-\textstyle\sum_{a=1}^k w_a}$
 it holds that $z_i=\max\hsset{-1,z_{i-1}-w_i}$ and
\begin{equation}\llabel{budget-sum}
 \sum_{a=1}^m\min\hsset{1+z_{a-1},w_a}
 =\sum_{a=1}^m\hsparen{z_{a-1}-z_a}
 =r-z_m=\min\hsset[\bigg]{1+r,\sum_{a=1}^m w_a}\dott
\end{equation}}
\argument{
 \lref{block-test};
 the fact that for all $a\in\N_0$ it holds that $2^{3+\max\hsset{0,a-1}}\ge8$;
}{that for all $i\in\N$, $\theta\in\Theta$, $r\in\hsset{0,1,\ldots,\hsceil{n^{17/5}}}$, $\omega\in\Omega$,
$h\in\N_0$ with
$h=\min\hsset{\mathbf L_i^\theta\hsparen{\omega}+1,\min\hsset{a\in\N_0\colon 2^{3+a}>r}}$
it holds that
\begin{equation}\llabel{search-draws}
 \hsset{a\in\N_0\colon a<h}
 =\hsset{a\in\N_0\colon\hsparen{a\le\mathbf L_i^\theta\hsparen{\omega}}\land\hsparen{2^{3+a}\le r}},
\end{equation}
\begin{equation}\llabel{block-test-work}
 8h\le r,\qquad\text{and}\qquad
 4h+\mathbf1_{\hsclosedopen{0,2^{3+\mathbf L_i^\theta\hsparen{\omega}}}}\hsparen{r}
 \le \min\hsset{r+1,2^{3+\mathbf L_i^\theta\hsparen{\omega}}}\dott
\end{equation}}
In the following for every $i\in\N$, $\theta\in\Theta$ let
$\iota_i^\theta=\hsparen{\iota_{i,1}^\theta,\ldots,\iota_{i,6\hsceil{n^{17/5}}+8}^\theta}
\in\hsparen{\coord{\registermodel\hsparen{\Omega,\mathfrak D_d,5,6\hsceil{n^{17/5}}+8}}{1}}^{6\hsceil{n^{17/5}}+8}$
satisfy for all $a\in\hsset{0,1,\ldots,\hsceil{n^{17/5}}}$ that
\begin{equation}\llabel{search-instructions}
 \iota_{i,1}^\theta=\hsparen[\Big]{0,2,\frac{32\nu_n-1}{64\nu_n},2},\qquad
 \iota_{i,6\hsceil{n^{17/5}}+8}^\theta=\hsparen{0,1,-1,0},
\end{equation}
\begin{equation}\llabel{search-budget-instructions}
 \iota_{i,6a+2}^\theta=\hsparen{0,3,2^{3+\max\hsset{0,a-1}},6a+3},\qquad
 \iota_{i,6a+3}^\theta=\hsparen{6,3,1,6a+4,6\hsceil{n^{17/5}}+8},
\end{equation}
\begin{equation}\llabel{search-oracle-instructions}
 \iota_{i,6a+4}^\theta=\hsparen{3,1,1,3,6a+5},\qquad
 \iota_{i,6a+5}^\theta=\hsparen{7,\hsparen{3,\hsparen{i,a}\mathbin{\tupleconcat}\theta},\varnothing,\hsparen{4},6a+6},
\end{equation}
\begin{equation}\llabel{search-branch-instructions}
 \iota_{i,6a+6}^\theta=\hsparen{6,4,2,6a+8,6a+7},\qquad
 \text{and}\qquad\iota_{i,6a+7}^\theta=\hsparen{0,5,a,0}\ifnocf.
\end{equation}
\cfload[.]
\startnewargseq
\argument{
 \cref{def:cost:register.register-instructions}; \cref{def:cost:register.register-transition};
 \cref{def:cost:register.register-programs}; \cref{def:cost:register.register-input-runs};
 \cref{set:cost:explicit.oracle-inputs}; \cref{set:cost:explicit.scalar-oracles}; \lref{unit-trace}; \lref{oracle-tag-count}; \lref{ideal-levels}; \lref{block-test};
 \lref{search-draws}; \lref{block-test-work}; \lref{search-instructions}; \lref{search-budget-instructions}; \lref{search-oracle-instructions}; \lref{search-branch-instructions};
 the fact that for all $a\in\N_0$ it holds that $2^{3+a}>a$;
}{that for all $i\in\N$, $\theta\in\Theta$ it holds that
$\hsparen{\Omega,\mathfrak D_d,5,6\hsceil{n^{17/5}}+8,2,\hsparen{1,5},\iota_i^\theta}\in\programspace\hsparen{\Omega,\mathfrak D_d,2}$
and that for all $i\in\N$, $\theta\in\Theta$, $\omega\in\Omega$, $r\in\hsset{0,1,\ldots,\hsceil{n^{17/5}}}$,
$s\in\N_0\cup\hsset{-1}$, $h\in\N_0$ with
$s=\max\hsset{-1,r-2^{3+\mathbf L_i^\theta\hsparen{\omega}}}$ and
$h=\min\hsset{\mathbf L_i^\theta\hsparen{\omega}+1,\min\hsset{a\in\N_0\colon 2^{3+a}>r}}$
there exists $\hsparen{\ell,p,v,\gamma,t}\in\registerrun\hsparen[\big]{\hsparen{\Omega,\mathfrak D_d,5,6\hsceil{n^{17/5}}+8,2,\hsparen{1,5},\iota_i^\theta},\hsparen{r,0,0,0,0},\omega}$
with $\ell=2+5h+2\mathbf1_{\hsset{-1}}\hsparen{s}$ and
$\#\hsset{a\in\N_0\cap\hsclosedopen{0,\ell}\colon t\hsparen{a}\ne0}=h$ such that
\begin{equation}\llabel{search-run}
 \begin{gathered}
 \#\registerrun\hsparen[\big]{\hsparen{\Omega,\mathfrak D_d,5,6\hsceil{n^{17/5}}+8,2,\hsparen{1,5},\iota_i^\theta},\hsparen{r,0,0,0,0},\omega}=1,\\
 \operatorname{sel}_{5,2}\hsparen{v\hsparen{\ell},\hsparen{1,5}}
 =\hsparen{s,\mathbf1_{\N_0}\hsparen{s}\mathbf L_i^\theta\hsparen{\omega}},
 \end{gathered}
\end{equation}
\begin{equation}\llabel{search-length-work}
 \text{and}\qquad
 \work\hsparen[\Big]{\mathop{\tupleconcat}\nolimits_{a=1}^{\ell}\hsparen{\gamma\hsparen{a-1}}}
 =4h+\mathbf1_{\hsset{-1}}\hsparen{s}\le r-s\dott
\end{equation}}
We claim that for all $m\in\N_0$, $\theta\in\Theta$, $k\in\hsset{0,1}$ it holds that
\begin{equation}\llabel{state-program-claim}
 \mathbb J_m^{\theta,k}\in
 \mathscr P_{d,2d+2,d+2}\hsparen{\hsclosedopen{0,\infty}\times\R^d\times\R^d\times\hsset{0,1,\ldots,\hsceil{n^{17/5}}},\mathscr R_m^\theta}.
\end{equation}
We now prove \lref{state-program-claim} by induction on $m\in\N_0$.
For the base case $m=0$:
\startnewargseq
\argument{
 \cref{def:cost:register.register-transition}; \cref{def:cost:register.register-input-runs};
 \lref{admissible-evaluations}; \lref{unit-trace}; \lref{ideal-initial-values};
 \lref{state-budget}; \lref{state-evaluation};
 the fact that for all $\tau\in\hsclosedopen{0,\infty}$, $x,y\in\R^d$, $r\in\hsset{0,1,\ldots,\hsceil{n^{17/5}}}$, $\omega\in\Omega$,
 $\hsparen{\ell,p,v,\gamma,t}\in\registerrun\hsparen[\big]{\hsparen{\Omega,\mathfrak D_d,3d+3,1,d+2,
 \hsparen{2d+2,2d+3,\ldots,3d+3},\hsparen{\hsparen{0,2d+3,0,0}}},\allowbreak
 \hsparen{\tau}\mathbin{\tupleconcat}x\mathbin{\tupleconcat}y\mathbin{\tupleconcat}\hsparen{r}\mathbin{\tupleconcat}0_{\R^{d+1}},\omega}$
 it holds that $\ell=1$, $\gamma\hsparen{0}=0$, and
 $\operatorname{sel}_{3d+3,d+2}\hsparen{v\hsparen{1},\hsparen{2d+2,2d+3,\ldots,3d+3}}
 =\hsparen{r}\mathbin{\tupleconcat}0_{\R^{d+1}}$;
}{that for all $\theta\in\Theta$, $k\in\hsset{0,1}$ it holds that
\begin{equation}\llabel{state-program-base}
 \mathscr R_0^\theta=0\qquad\text{and}\qquad
 \mathbb J_0^{\theta,k}\in
 \mathscr P_{d,2d+2,d+2}\hsparen{\hsclosedopen{0,\infty}\times\R^d\times\R^d\times\hsset{0,1,\ldots,\hsceil{n^{17/5}}},\mathscr R_0^\theta}\dott
\end{equation}}
This proves \lref{state-program-claim} in the base case $m=0$.
For the induction step we assume that there exists $j\in\N_0$ which satisfies for all
$\theta\in\Theta$, $k\in\hsset{0,1}$ that
\begin{equation}\llabel{state-program-hypothesis}
 \mathbb J_j^{\theta,k}\in
 \mathscr P_{d,2d+2,d+2}\hsparen{\hsclosedopen{0,\infty}\times\R^d\times\R^d\times\hsset{0,1,\ldots,\hsceil{n^{17/5}}},\mathscr R_j^\theta}.
\end{equation}
In the following for every $i\in\N$, $\theta\in\Theta$ let $\mathscr V_i^\theta\colon\Omega\to\N$ satisfy
for all $\omega\in\Omega$, $\ell\in\N_0$ with $\ell=\mathbf L_i^\theta\hsparen{\omega}$ that
\begin{equation}\llabel{pair-budget}
 \mathscr V_i^\theta\hsparen{\omega}
 =2^{3+\ell}+\sum_{s=2}^3\sum_{a=1}^{\hsfloor{2^{\ell+2-s}}}
 \mathbf W_j^{\theta\mathbin{\tupleconcat}\hsparen{s,i,1,a}}\hsparen{\omega}
\end{equation}
and let $\mathscr E_i^\theta\colon\hsclosedopen{0,\infty}\times\R^d\times\hsset{0,1,\ldots,\hsceil{n^{17/5}}}\times\Omega\to\R^{2d+2}$
and $\mathscr U_i^\theta\colon\hsclosedopen{0,\infty}\times\R^d\times\hsset{0,1,\ldots,\hsceil{n^{17/5}}}\times\Omega\to\hsclosedopen{0,\infty}$
satisfy for all $\tau\in\hsclosedopen{0,\infty}$, $x\in\R^d$, $r\in\hsset{0,1,\ldots,\hsceil{n^{17/5}}}$,
$\omega\in\Omega$, $\ell\in\N_0$, $q\in\N_0\cup\hsset{-1}$
with $\ell=\mathbf L_i^\theta\hsparen{\omega}$ and $q=\max\hsset{-1,r-\mathscr V_i^\theta\hsparen{\omega}}$ that
\begin{equation}\llabel{pair-output}
 \mathscr E_i^\theta\hsparen{\tau,x,r,\omega}
 =\hsparen[\Bigg]{q,\frac{\mathbf1_{\N_0}\hsparen{q}\hsparen{64\nu_n}^{\ell+1}}
 {\hsceil{\hsparen{\nu_n}^{5/4}}\hsparen{32\nu_n+1}\hsparen{32\nu_n-1}^{\ell}}
 \sum_{b=0}^1\hsparen{-1}^b\mathbf P_{j+1,\ell-b}^{\theta\mathbin{\tupleconcat}\hsparen{2+b,i}}\hsparen{\tau,x,\omega}}
\end{equation}
\begin{equation}\llabel{pair-work}
 \text{and}\qquad
 \mathscr U_i^\theta\hsparen{\tau,x,r,\omega}=128\hsparen{d+1}^2\hsparen{r-q}-\hsparen{2d+2}\ifnocf.
\end{equation}
\cfload[.]
\startnewargseq
\argument{
 \cref{def:cost:register.register-instructions}; \cref{def:cost:register.register-transition};
 \cref{def:cost:register.register-programs}; \cref{def:cost:register.register-input-runs};
 \cref{set:cost:work.work-sequence}; \lref{admissible-evaluations}; \lref{unit-trace}; \lref{ideal-initial-values};
 \lref{auxiliary-level-estimates}; \lref{observation-work}; \lref{state-budget}; \lref{state-evaluation};
 \lref{budget-sum}; \lref{search-run}; \lref{search-length-work};
 \lref{state-program-hypothesis}; \lref{pair-budget}; \lref{pair-output}; \lref{pair-work};
 the fact that for all $r,\ell\in\N_0$ with $r<2^{3+\ell}$ it holds that
 $r+1+\hsparen{2d+2}\le128\hsparen{d+1}^2\hsparen{r+1}$;
 the fact that for all $\ell\in\N_0$ it holds that
 $4\hsparen{\ell+1}+2+\hsparen{2^\ell+\hsfloor{2^{\ell-1}}}\hsbrackets{1+\hsparen{d+1}+64\hsparen{d+1}^2+\hsparen{2d+1}}
 +\ell+4\hsparen{2d+1}+\hsparen{2d+2}\le128\hsparen{d+1}^2\hsparen{2^{3+\ell}}$;
 the fact that for all $\ell\in\N_0$ it holds that
 $\ell\le 2^\ell+\hsfloor{2^{\ell-1}}\le 2^{3+\ell}$;
 the fact that for all $\eta\in\Theta$, $\tau\in\hsclosedopen{0,\infty}$, $x\in\R^d$,
 $r\in\hsset{0,1,\ldots,\hsceil{n^{17/5}}}$, $\omega\in\Omega$
 it holds that $\coord{\mathbb J_j^{\eta,0}\hsparen{\tau,x,0,r,\omega}}{1}
 =\max\hsset{-1,r-\mathbf W_j^\eta\hsparen{\omega}}$;
}{that for all $i\in\N$, $\theta\in\Theta$ it holds that
\begin{equation}\llabel{pair-program}
 \mathscr E_i^\theta\in\mathscr P_{d,d+2,2d+2}\hsparen{\hsclosedopen{0,\infty}\times\R^d\times\hsset{0,1,\ldots,\hsceil{n^{17/5}}},\mathscr U_i^\theta}\dott
\end{equation}}
In the following let $K=\hsparen{1,4d+4,4d+5,\ldots,6d+4}$,
$\delta=\hsparen{\delta_1,\delta_2,\ldots,\delta_{2d+2}}\in\hsparen{\coord{\registermodel\hsparen{\Omega,\mathfrak D_d,6d+5,2d+2}}{1}}^{2d+2}$
satisfy for all $i\in\hsset{1,2,\ldots,2d+1}$ that
\begin{equation}\llabel{pair-addition-code}
 \delta_1=\hsparen{6,6d+5,1,2,0}
 \qquad\text{and}\qquad
 \delta_{i+1}=\hsparen{2,4d+3+i,1+i,2d+2+i,\hsparen{i+2}\mathbf1_{\hsclosedopen{1,2d+1}}\hsparen{i}},
\end{equation}
and let $\mathcal G=\hsparen{\Omega,\mathfrak D_d,6d+5,2d+2,2d+2,K,\delta}$ \cfload.
\startnewargseq
\argument{
 \cref{def:cost:register.register-selection}; \cref{def:cost:register.register-replacement};
 \cref{def:cost:register.register-arithmetic}; \cref{def:cost:register.register-instructions};
 \cref{def:cost:register.register-transition}; \cref{def:cost:register.register-programs};
 \cref{def:cost:register.register-runs}; \cref{def:cost:register.register-input-runs};
 \lref{unit-trace}; \lref{pair-addition-code};
}{that $\mathcal G\in\programspace\hsparen{\Omega,\mathfrak D_d,2d+2}$ and that for all
$q\in\N_0\cup\hsset{-1}$, $x,y\in\R^{2d+1}$, $\omega\in\Omega$,
$z\in\R^{6d+5}$ with $z=\hsparen{q}\mathbin{\tupleconcat}x\mathbin{\tupleconcat}y\mathbin{\tupleconcat}0_{\R^{2d+2}}$
there exists $\hsparen{\ell,p,v,\gamma,t}\in\registerrun\hsparen{\mathcal G,z,\omega}$
with $\#\registerrun\hsparen{\mathcal G,z,\omega}=1$ such that
\begin{equation}\llabel{pair-addition-output}
 p\hsparen{1}=2\mathbf1_{\N_0}\hsparen{q},\qquad
 \operatorname{sel}_{6d+5,2d+2}\hsparen{v\hsparen{\ell},K}
 =\hsparen{q,\mathbf1_{\N_0}\hsparen{q}\hsparen{x+y}},
\end{equation}
\begin{equation}\llabel{pair-addition-work}
 \text{and}\qquad
 \work\hsparen[\Big]{\mathop{\tupleconcat}\nolimits_{i=1}^\ell\hsparen{\gamma\hsparen{i-1}}}
 =1+\hsparen{2d+1}\mathbf1_{\N_0}\hsparen{q}\le 2d+2\dott
\end{equation}}
\argument{
 \lref{budget-sum}; \lref{pair-budget}; \lref{pair-output}; \lref{pair-work};
}{that for all $\theta\in\Theta$, $m\in\N$, $\tau\in\hsclosedopen{0,\infty}$, $x\in\R^d$,
$r\in\hsset{0,1,\ldots,\hsceil{n^{17/5}}}$, $\omega\in\Omega$,
$z=\hsparen{z_0,\ldots,z_m}\in\hsparen{\N_0\cup\hsset{-1}}^{m+1}$, $k\in\hsset{1,2,\ldots,m}$
with $z_0=r$, $\forall\,i\in\hsset{1,2,\ldots,m}\colon
z_i=\max\hsset[\big]{-1,r-\textstyle\sum_{l=1}^i\mathscr V_l^\theta\hsparen{\omega}}$,
and $z_{k-1}\ge0$ it holds that
$\coord{\mathscr E_k^\theta\hsparen{\tau,x,z_{k-1},\omega}}{1}=z_k$ and
\begin{equation}\llabel{pair-sum-work}
 \begin{aligned}
 &\sum_{i\in\N\cap\hsbrackets{1,m},\,z_{i-1}\ge0}
 \hsbrackets{\mathscr U_i^\theta\hsparen{\tau,x,z_{i-1},\omega}+2d+2}\\
 &\qquad=128\hsparen{d+1}^2\sum_{i=1}^m\hsparen{z_{i-1}-z_i}
 =128\hsparen{d+1}^2\min\hsset[\bigg]{r+1,\sum_{i=1}^m\mathscr V_i^\theta\hsparen{\omega}}\dott
 \end{aligned}
\end{equation}}
\argument{
 \cref{def:cost:register.register-selection}; \cref{def:cost:register.register-instructions};
 \cref{def:cost:register.register-transition}; \cref{def:cost:register.register-programs};
 \cref{def:cost:register.register-input-runs}; \cref{set:cost:work.work-sequence};
 \cref{set:cost:explicit.eq:cost:scheme:angles}; \cref{set:cost:explicit.oracle-inputs}; \cref{set:cost:explicit.scalar-oracles};
 \lref{admissible-evaluations}; \lref{unit-trace}; \lref{oracle-tag-count}; \lref{ideal-levels}; \lref{auxiliary-level-estimates}; \lref{ideal-coefficients}; \lref{ideal-state};
 \lref{ideal-charge}; \lref{position-measurability}; \lref{observation-work}; \lref{block-angle-work};
 \lref{state-budget}; \lref{state-evaluation}; \lref{budget-sum};
 \lref{state-program-hypothesis}; \lref{pair-budget}; \lref{pair-output}; \lref{pair-work}; \lref{pair-program};
 \lref{pair-addition-code}; \lref{pair-addition-output}; \lref{pair-addition-work}; \lref{pair-sum-work};
 the fact that $2+64\hsparen{d+1}^2+20+2d+8d+8+6\hsparen{d+1}+1\le128\hsparen{d+1}^2$;
 the fact that for all $\theta\in\Theta$ it holds that
 $\mathbf W_{j+1}^\theta=1+\mathbf W_j^{\theta\mathbin{\tupleconcat}\hsparen{2}}
 +\sum_{i=1}^{\hsceil{\hsparen{\nu_n}^{5/4}}}\mathscr V_i^{\theta\mathbin{\tupleconcat}\hsparen{1}}$;
 the fact that for all $r\in\N_0$ it holds that $\max\hsset{-1,r-1}=r-1$;
}{that for all $\theta\in\Theta$, $k\in\hsset{0,1}$ it holds that
\begin{equation}\llabel{state-program-successor}
 \mathbb J_{j+1}^{\theta,k}\in
 \mathscr P_{d,2d+2,d+2}\hsparen{\hsclosedopen{0,\infty}\times\R^d\times\R^d\times\hsset{0,1,\ldots,\hsceil{n^{17/5}}},\mathscr R_{j+1}^\theta}\dott
\end{equation}}
\argument{
 \lref{state-program-base}; \lref{state-program-successor}; induction;
}{\lref{state-program-claim}\dott}

\startnewargseq
\argument{
 \cref{def:cost:register.register-transition}; \cref{set:cost:work.work-sequence};
 \lref{admissible-evaluations}; \lref{unit-trace}; \lref{ideal-fields}; \lref{block-abort}; \lref{ideal-block};
 \lref{stopped-ideal-output}; \lref{state-budget}; \lref{state-evaluation}; \lref{budget-sum}; \lref{state-program-claim};
 the fact that for all $\mu,i\in\N$, $x\in\R^d$, $r\in\hsset{0,1,\ldots,\hsceil{n^{17/5}}}$, $\omega\in\Omega$ it holds that
 $\coord{\mathbb J_{\nu_n}^{\hsparen{\mu,i},0}\hsparen{\sqrt T,x,0,r,\omega}}{1}
 =\max\hsset{-1,r-\mathbf W_{\nu_n}^{\hsparen{\mu,i}}\hsparen{\omega}}$;
 the fact that for all $r,s\in\N_0$ it holds that $\max\hsset{-1,r-s}=-1$ if and only if $s>r$;
 the fact that for all $m\in\N$ with $m=\hsceil{n^{9/8}}$ it holds that
 $m+\hsparen{m-1}+1=2m\le2\hsceil{n^{17/5}}$;
}{that for all $\mu\in\N$ it holds that
\begin{equation}\llabel{block-total-work}
 \begin{aligned}
 &\hsparen{\R^d\times\Omega\ni\hsparen{x,\omega}\mapsto\hsparen{U_{d,n}^{\mu,x}\hsparen{\omega}}\in\R^1}\\
 &\qquad\in\mathscr Q_{d,d,1}\hsparen{128\hsparen{d+1}^2\hsparen{\hsceil{n^{17/5}}+1}+2\hsceil{n^{9/8}}}
 \subseteq\mathscr Q_{d,d,1}\hsparen{10^4\hsparen{d+1}^2\hsparen{\hsceil{n^{17/5}}+1}}\dott
 \end{aligned}
\end{equation}}
\startnewargseq
\argument{
 \lref{ideal-fields}; \lref{root-independence}; \lref{state-measurability};
 \lref{positive-time-fields}; \lref{explicit-state-address-law};
}{that for all $\mu\in\N$, $x\in\R^d$ it holds that
 $\mathbf B_{\nu_n}^{\hsparen{\mu,i}}\hsparen{\sqrt T,x,0}$,
 $i\in\N\cap\hsbrackets{1,\hsceil{n^{9/8}}}$, are \iid\ and that
\begin{equation}\llabel{block-samples-iid}
 \hsparen{\mathbf B_{\nu_n}^{\hsparen{\mu,1}}\hsparen{\sqrt T,x,0}}_*\hsparen{\Prob}
 =\hsparen{\mathbf B_{\nu_n}^{\hsparen{1}}\hsparen{\sqrt T,x,0}}_*\hsparen{\Prob}\dott
\end{equation}}
\argument{
 \cref{lem:sample:mean.eq:sample:mean} in \cref{lem:sample:mean}
 (applied for every $\mu\in\N$, $x\in\R^d$ when $\nu_n\ge\hsparen{144\Lambda_{11}/\Lambda_6}^{20}$ with
 $\hsparen{\Omega,\mathcal S,\Prob}\curvearrowleft\hsparen{\Omega,\mathcal F,\Prob}$,
 $p\curvearrowleft15/8$, $m\curvearrowleft\hsceil{n^{9/8}}$, $\mathcal E\curvearrowleft\R$,
 $\hsinner{\cdot,\cdot}_{\mathcal E}\curvearrowleft\hsparen{\R^2\ni\hsparen{a,b}\mapsto ab\in\R}$,
 $\hsnorm{\cdot}_{\mathcal E}\curvearrowleft\hsabs{\cdot}$,
 $\hsparen{\mathcal Z_i}_{i\in\N\cap\hsbrackets{1,m}}\curvearrowleft
 \hsparen{\coord{\mathbf B_{\nu_n}^{\hsparen{\mu,i}}\hsparen{\sqrt T,x,0}}{1}}_{i\in\N\cap\hsbrackets{1,\hsceil{n^{9/8}}}}$
 in the notation of \cref{lem:sample:mean});
 \lref{ideal-block}; \lref{eq:explicit:root-mean}; \lref{block-samples-iid};
 the fact that for all $z\in\R^{d+1}$ it holds that $\hsabs{\coord{z}{1}}\le\hsabs{z}$;
}{that for all $\mu\in\N$, $x\in\R^d$ with $\nu_n\ge\hsparen{144\Lambda_{11}/\Lambda_6}^{20}$ it holds that
\begin{equation}\llabel{ideal-block-error}
 \E\hsbrackets{\mathscr S_\mu^x}=v_{\nu_n}\hsparen{T,x}
 \qquad\text{and}\qquad
 \LpNorm{\mathscr S_\mu^x-v_{\nu_n}\hsparen{T,x}}_{L^{15/8}\hsparen{\Prob;\R}}\le2\Lambda_{10} n^{-21/40}\dott
\end{equation}}
\argument{
 \cref{set:cost:explicit.eq:cost:scheme:allocations}; \lref{threshold-ratios}; \lref{picard-ratio}; \lref{factorial-threshold};
 the fact that for all $j\in\N$ with $j\ge\Lambda_{13}$ it holds that
 $51e^{9/4}\le\hsparen{j+1}^{1/40}$ and $4\hsparen{\Lambda_{12}}^2\le\hsparen{j+2}^{1/50}$;
 the fact that $\nu_n!\le n<\hsparen{\nu_n+1}!$;
}{that if $n\ge\varrho!$, then
\begin{equation}\llabel{median-parameters}
 \nu_n\ge\hsparen[\bigg]{\frac{144\Lambda_{11}}{\Lambda_6}}^{20},\qquad
 \chi_n\ge3,\qquad a_{\nu_n}\le\max\hsset{a_{\varrho},a_{\varrho+1}},
\end{equation}
\begin{equation}\llabel{median-threshold}
 16\Lambda_{10} n^{-1/2}\le\mathfrak R,
 \qquad\text{and}\qquad
 8^{-15/8}n^{-3/64}+\frac{12\hsparen{51\hsparen{\nu_n}^{9/4}}^{\nu_n}}{n^{91/40}}\le\frac18\dott
\end{equation}}
\argument{
 \cref{set:cost:explicit.eq:cost:scheme:allocations}; \lref{median-parameters}; \lref{median-threshold};
}{that if $n\ge\varrho!$, then for all $h\in\N$, $v,\delta\in\hsparen{0,\infty}$
with $v=2\Lambda_{10} n^{-21/40}$, $\delta=16\Lambda_{10} n^{-1/2}$, and $h=\chi_n$ it holds that
\begin{equation}\llabel{median-tail}
 \hsparen[\bigg]{\frac{v}{\mathfrak R}}^{15/8}
 \le\hsparen[\bigg]{\frac{v}{\delta}}^{15/8}
 =8^{-15/8}n^{-3/64}\le\frac18-\frac{12\hsparen{51\hsparen{\nu_n}^{9/4}}^{\nu_n}}{n^{91/40}},
\end{equation}
\begin{equation}\llabel{median-exponents}
 \frac{32}{15h-17}\le2,
 \qquad\text{and}\qquad
 2^h8^{-(h+1)/2}\le2^{-h/2}\le\frac1n\dott
\end{equation}}
\argument{
 \cref{lem:cost:median-projection.eq:cost:median-projection} in \cref{lem:cost:median-projection}
 (applied for every $x\in\R^d$ when $n\ge\varrho!$ with
 $\hsparen{\Omega,\mathcal F,\Prob}\curvearrowleft\hsparen{\Omega,\mathcal F,\Prob}$,
 $A\curvearrowleft\mathfrak R$, $p\curvearrowleft15/8$, $h\curvearrowleft\chi_n$,
 $\vartheta\curvearrowleft v_{\nu_n}\hsparen{T,x}$, $v\curvearrowleft2\Lambda_{10} n^{-21/40}$,
 $\alpha\curvearrowleft12\hsparen{51\hsparen{\nu_n}^{9/4}}^{\nu_n}n^{-91/40}$, $\delta\curvearrowleft16\Lambda_{10} n^{-1/2}$,
 $\varphi\curvearrowleft\Pi$,
 $\hsparen{E_i}_{i\in\N\cap\hsbrackets{1,h}}\curvearrowleft\hsparen{E_\mu}_{\mu\in\N\cap\hsbrackets{1,\chi_n}}$,
 $\hsparen{V_i}_{i\in\N\cap\hsbrackets{1,h}}\curvearrowleft\hsparen{\mathscr S_\mu^x}_{\mu\in\N\cap\hsbrackets{1,\chi_n}}$,
 $\hsparen{X_i}_{i\in\N\cap\hsbrackets{1,h}}\curvearrowleft\hsparen{U_{d,n}^{\mu,x}}_{\mu\in\N\cap\hsbrackets{1,\chi_n}}$,
 $M\curvearrowleft V_{d,n}^x$ in the notation of \cref{lem:cost:median-projection});
 \cref{set:cost:explicit.eq:cost:scheme:allocations}; \lref{eq:cost:auxiliary-median}; \lref{order-statistics};
 \lref{stopped-ideal-output}; \lref{root-independence}; \lref{block-measurability};
 \lref{picard-clamp-radius}; \lref{abort-bound}; \lref{ideal-block-error}; \lref{median-parameters}; \lref{median-threshold}; \lref{median-tail}; \lref{median-exponents};
 the assumption that $\Pi\in\hsset{\mathrm{id}_{\R},\clip_{-\mathfrak R,\mathfrak R}}$;
 the fact that for all $\mu\in\N$, $x\in\R^d$ it holds that
 $\sigma\hsparen{\mathscr S_\mu^x,\mathbf1_{E_\mu}}\subseteq\mathscr F_{\hsparen{\mu}}$;
 the fact that for all $h,k\in\N$, $y\in\R^h$ with $2k=h+1$ it holds that
 $\operatorname{median}\hsparen{y}=\coord{\mathcal O_h\hsparen{y}}{k}$;
}{that if $n\ge\varrho!$, then for all $x\in\R^d$ it holds that
\begin{equation}\llabel{median-sampling-error}
 \begin{aligned}
 \LpNorm{V_{d,n}^x-v_{\nu_n}\hsparen{T,x}}_{L^2\hsparen{\Prob;\R}}^2
 &\le\frac{256\hsparen{\Lambda_{10}}^2}{n}+\mathfrak R^2
 \hsparen[\bigg]{1+\frac{32}{15\chi_n-17}}2^{\chi_n}8^{-(\chi_n+1)/2}\\
 &\le\frac{256\hsparen{\Lambda_{10}}^2+3\mathfrak R^2}{n}\dott
 \end{aligned}
\end{equation}}
\argument{
 \cref{set:cost:explicit.eq:cost:scheme:allocations}; \lref{eq:explicit:smoothing-error}; \lref{picard-value-error}; \lref{median-parameters}; \lref{median-sampling-error};
 the fact that $n^{49/100}\hsparen{\Lambda_{12}}^{\nu_n}\le a_{\nu_n}\Gamma\hsparen{1+\nu_n/2}$;
 the triangle inequality;
}{that if $n\ge\varrho!$, then
\begin{equation}\llabel{error-components}
 \sup_{x\in\R^d}\LpNorm{V_{d,n}^x-u_d\hsparen{T,x}}_{L^2\hsparen{\Prob;\R}}
 \le\frac{\hsparen{256\hsparen{\Lambda_{10}}^2+3\mathfrak R^2}^{1/2}}{\sqrt n}
 +\frac{\mathfrak R a_{\nu_n}}{n^{49/100}}
 +\frac{e^{\Lambda_2 T}\hsparen{L_1+T\Lambda_2}}n\dott
\end{equation}}
\argument{
 \lref{root-seeds}; \lref{block-measurability}; \lref{block-total-work}; \lref{median-parameters}; \lref{error-components};
 the fact that for all $\mu\in\N$ it holds that $\mathscr F_{\hsparen{\mu}}\subseteq\mathcal F$;
 the fact that for all $m\in\N$ it holds that $m^{-1}\le m^{-1/2}\le m^{-49/100}$;
 the fact that $d,n\in\N$ were arbitrary;
}{\lref{block-output-measurability,block-evaluation-claim,eq:explicit:finite-error}\dott}

\startnewargseq
\argument{
 \cref{set:cost:explicit.eq:cost:scheme:allocations};
 \lref{eq:cost:optional-clipping-output}; \lref{eq:cost:auxiliary-median}; \lref{block-output-measurability};
 the fact that $\Pi$ is continuous;
 the fact that for all $a,b\in\R$ it holds that
 $\max\hsset{a,b}=\hsparen{a+b+\hsabs{a-b}}/2$ and $\min\hsset{a,b}=-\max\hsset{-a,-b}$;
}{that for all $d,n\in\N$, $x\in\R^d$, $J\in\mathcal B\hsparen{\R}$ it holds that
\begin{equation}\llabel{median-measurability}
 \hsparen{V_{d,n}^x}^{-1}\hsparen{J}\in\mathcal F,\qquad
 \hsparen{\mathbb{U}_{d,n}^x}^{-1}\hsparen{J}\in\mathcal F,\qquad\text{and}\qquad
 \mathbb{U}_{d,n}^x=V_{d,n!}^x\dott
\end{equation}}
\argument{
 \lref{admissible-evaluations}; \lref{block-evaluation-claim};
}{that for all $d,n,\mu\in\N$ there exists
$\mathcal K_{d,n,\mu}\in\programspace\hsparen{\Omega,\mathfrak D_d,1}$ with $\coord{\mathcal K_{d,n,\mu}}{3}\ge d$
which satisfies that for all $m\in\N$, $x\in\R^d$, $z\in\R^m$, $\omega\in\Omega$
with $m=\coord{\mathcal K_{d,n,\mu}}{3}$ and
$z=x\mathbin{\tupleconcat}\mathop{\tupleconcat}\nolimits_{j=1}^{m-d}\hsparen{0}$
there exists $\hsparen{\ell,p,v,\gamma,t}\in\registerrun\hsparen{\mathcal K_{d,n,\mu},z,\omega}$ such that
\begin{equation}\llabel{block-run}
 \#\registerrun\hsparen{\mathcal K_{d,n,\mu},z,\omega}=1,\qquad
 \operatorname{sel}_{m,1}\hsparen{v\hsparen{\ell},\coord{\mathcal K_{d,n,\mu}}{6}}
 =\hsparen{U_{d,n}^{\mu,x}\hsparen{\omega}},
\end{equation}
\begin{equation}\llabel{single-block-work}
 \text{and}\qquad
 \work\hsparen[\Big]{\mathop{\tupleconcat}\nolimits_{j=1}^{\ell}\hsparen{\gamma\hsparen{j-1}}}
 \le 10^4\hsparen{d+1}^2\hsparen{\hsceil{n^{17/5}}+1}\dott
\end{equation}}
In the following for every $d,h,i\in\N$ with $i<h$ let
\begin{equation}\llabel{comparison-program}
 \begin{aligned}
 \mathcal Z_{d,h,i}=\hsparen[\Big]{&\Omega,\mathfrak D_d,h+1,4,h,\hsparen{1,2,\ldots,h},\\
 &\hsparen{\hsparen{6,i,i+1,0,2},\hsparen{1,h+1,i,3},\hsparen{1,i,i+1,4},\hsparen{1,i+1,h+1,0}}}\ifnocf.
 \end{aligned}
\end{equation}
\cfload[.]
\startnewargseq
\argument{
 \cref{def:cost:register.register-instructions}; \cref{def:cost:register.register-transition};
 \cref{def:cost:register.register-programs}; \cref{def:cost:register.register-input-runs};
 \lref{admissible-evaluations}; \lref{compare-entries}; \lref{unit-trace}; \lref{comparison-program};
 the fact that for all $d,h\in\N$, $i\in\N\cap\hsclosedopen{1,h}$, $y=\hsparen{y_1,\ldots,y_h}\in\R^h$, $\omega\in\Omega$,
 $\hsparen{\ell,p,v,\gamma,t}\in\registerrun\hsparen{\mathcal Z_{d,h,i},y\mathbin{\tupleconcat}\hsparen{0},\omega}$,
 $a\in\N_0\cap\hsclosedopen{0,\ell}$ it holds that
 $\ell=1+3\mathbf1_{\hsparen{0,\infty}}\hsparen{y_i-y_{i+1}}$,
 $\gamma\hsparen{a}=\mathbf1_{\hsset{0}}\hsparen{a}$, and $t\hsparen{a}=0$;
 the assumption that $\Pi\in\hsset{\mathrm{id}_{\R},\clip_{-\mathfrak R,\mathfrak R}}$;
}{that for all $d,h,i\in\N$ with $i<h$ it holds that
\begin{equation}\llabel{compare-work}
 \hsparen{\R^h\times\Omega\ni\hsparen{y,\omega}\mapsto\rho_{h,i}\hsparen{y}\in\R^h}
 \in\mathscr Q_{d,h,h}\hsparen{1}
\end{equation}
and that for all $d\in\N$ it holds that
\begin{equation}\llabel{projection-work}
 \hsparen{\R\times\Omega\ni\hsparen{y,\omega}\mapsto\hsparen{\Pi\hsparen{y}}\in\R^1}
 \in\mathscr Q_{d,1,1}\hsparen{2}\dott
\end{equation}}
We claim that for all $h,d\in\N$ it holds that
\begin{equation}\llabel{sort-work}
 \hsparen{\R^h\times\Omega\ni\hsparen{y,\omega}\mapsto\mathcal O_h\hsparen{y}\in\R^h}
 \in\mathscr Q_{d,h,h}\hsparen[\bigg]{\frac{h\hsparen{h-1}}{2}}.
\end{equation}
We now prove \lref{sort-work} by induction on $h\in\N$.
For the base case $h=1$:
\startnewargseq
\argument{
 \cref{def:cost:register.register-transition}; \lref{admissible-evaluations}; \lref{order-statistics};
 the fact that $\mathcal O_1=\mathrm{id}_{\R^1}$;
}{that for all $d\in\N$ it holds that
\begin{equation}\llabel{sort-work-base}
 \hsparen{\R^1\times\Omega\ni\hsparen{y,\omega}\mapsto\mathcal O_1\hsparen{y}\in\R^1}
 \in\mathscr Q_{d,1,1}\hsparen{0}\dott
\end{equation}}
This proves \lref{sort-work} in the base case $h=1$.
For the induction step we assume that there exists $\ell\in\N$ which satisfies for all $d\in\N$ that
\begin{equation}\llabel{sort-work-hypothesis}
 \hsparen{\R^\ell\times\Omega\ni\hsparen{y,\omega}\mapsto\mathcal O_\ell\hsparen{y}\in\R^\ell}
 \in\mathscr Q_{d,\ell,\ell}\hsparen[\bigg]{\frac{\ell\hsparen{\ell-1}}{2}}.
\end{equation}
\startnewargseq
\argument{
 \cref{def:cost:register.register-transition}; \cref{set:cost:work.work-sequence};
 \lref{admissible-evaluations}; \lref{order-statistics}; \lref{compare-entries};
 \lref{compare-work}; \lref{sort-work-hypothesis};
 the fact that for all $y\in\R^\ell$, $t\in\R$, $z=\hsparen{z_0,\ldots,z_\ell}\in\hsparen{\R^{\ell+1}}^{\ell+1}$
 with $z_0=\mathcal O_\ell\hsparen{y}\mathbin{\tupleconcat}\hsparen{t}$ and
 $\forall\,i\in\N\cap\hsbrackets{1,\ell}\colon z_i=\rho_{\ell+1,\ell+1-i}\hsparen{z_{i-1}}$
 it holds that $z_\ell=\mathcal O_{\ell+1}\hsparen{y\mathbin{\tupleconcat}\hsparen{t}}$;
 the fact that $\ell\hsparen{\ell-1}/2+\ell=\hsparen{\ell+1}\ell/2$;
}{that for all $d\in\N$ it holds that
\begin{equation}\llabel{sort-work-successor}
 \hsparen{\R^{\ell+1}\times\Omega\ni\hsparen{y,\omega}\mapsto\mathcal O_{\ell+1}\hsparen{y}\in\R^{\ell+1}}
 \in\mathscr Q_{d,\ell+1,\ell+1}\hsparen[\bigg]{\frac{\hsparen{\ell+1}\ell}{2}}\dott
\end{equation}}
\argument{
 \lref{sort-work-base}; \lref{sort-work-successor}; induction;
}{\lref{sort-work}\dott}

\startnewargseq
\argument{
 \cref{def:cost:register.register-instructions}; \cref{def:cost:register.register-transition};
 \cref{def:cost:register.register-programs}; \cref{def:cost:register.register-input-runs};
 \cref{set:cost:work.work-sequence}; \cref{set:cost:explicit.eq:cost:scheme:allocations};
 \lref{eq:cost:auxiliary-median}; \lref{admissible-evaluations}; \lref{order-statistics}; \lref{unit-trace};
 \lref{block-run}; \lref{single-block-work}; \lref{projection-work}; \lref{sort-work};
 the fact that for all $d,n,k\in\N$, $x\in\R^d$, $\omega\in\Omega$ with $2k=\chi_n+1$ it holds that
 $V_{d,n}^x\hsparen{\omega}=\Pi\hsparen{\coord{\mathcal O_{\chi_n}\hsparen{U_{d,n}^{1,x}\hsparen{\omega},\ldots,U_{d,n}^{\chi_n,x}\hsparen{\omega}}}{k}}$;
 the fact that for all $n\in\N$ it holds that $\chi_n\le2+2\log_2 n\le3\hsparen{1+\ln n}\le3n$
 and $\hsceil{n^{17/5}}+1\le3n^{17/5}$;
}{that for all $d,n\in\N$ there exists
$\mathcal R_{d,n}\in\programspace\hsparen{\Omega,\mathfrak D_d,1}$ with $\coord{\mathcal R_{d,n}}{3}\ge d$
which satisfies that for all $m\in\N$, $x\in\R^d$, $z\in\R^m$, $\omega\in\Omega$
with $m=\coord{\mathcal R_{d,n}}{3}$ and
$z=x\mathbin{\tupleconcat}\mathop{\tupleconcat}\nolimits_{j=1}^{m-d}\hsparen{0}$
there exists $\hsparen{\ell,p,v,\gamma,t}\in\registerrun\hsparen{\mathcal R_{d,n},z,\omega}$ such that
\begin{equation}\llabel{auxiliary-median-run}
 \#\registerrun\hsparen{\mathcal R_{d,n},z,\omega}=1,\qquad
 \operatorname{sel}_{m,1}\hsparen{v\hsparen{\ell},\coord{\mathcal R_{d,n}}{6}}
 =\hsparen{V_{d,n}^x\hsparen{\omega}},
\end{equation}
\begin{equation}\llabel{eq:cost:display-split:16}
 \begin{aligned}
 \text{and}\qquad
 \work\hsparen[\Big]{\mathop{\tupleconcat}\nolimits_{j=1}^{\ell}\hsparen{\gamma\hsparen{j-1}}}
 &\le 10^4\chi_n\hsparen{d+1}^2\hsparen{\hsceil{n^{17/5}}+1}+\frac{\chi_n\hsparen{\chi_n-1}}{2}+2\\
 &\le 5\hsparen{10^5}\hsparen{d+1}^2n^{17/5}\hsparen{1+\ln n}\dott
 \end{aligned}
\end{equation}}
In the following for every $d,n\in\N$ let $\mathcal T_{d,n}=\mathcal R_{d,n!}$
and let $\mathbf S_{d,n}\colon\R^d\times\Omega\to\mathsf{Trace}\backslash\hsset{\infty}$ satisfy for all
$x\in\R^d$, $z\in\R^{\coord{\mathcal T_{d,n}}{3}}$, $\omega\in\Omega$,
$\hsparen{\ell,p,v,\gamma,t}\in\registerrun\hsparen{\mathcal T_{d,n},z,\omega}$
with $z=x\mathbin{\tupleconcat}\mathop{\tupleconcat}\nolimits_{j=1}^{\coord{\mathcal T_{d,n}}{3}-d}\hsparen{0}$ that
\begin{equation}\llabel{median-trace}
 \mathbf S_{d,n}\hsparen{x,\omega}
 =\mathop{\tupleconcat}\nolimits_{j=1}^{\ell}\hsparen{\gamma\hsparen{j-1}}\ifnocf.
\end{equation}
\cfload[.]
\startnewargseq
\argument{
 \cref{set:cost:work.work-trace}; \lref{oracle-tag-count}; \lref{median-measurability};
 \lref{auxiliary-median-run}; \lref{eq:cost:display-split:16}; \lref{median-trace};
}{that \cref{cor:cost:autonomous-explicit.evaluation} holds and that for all $d,n\in\N$ it holds that
\begin{equation}\llabel{eq:explicit:finite-work}
 \sup_{x\in\R^d,\,\omega\in\Omega}\work\hsparen{\mathbf S_{d,n}\hsparen{x,\omega}}
 \le10^6\hsparen{d+1}^2\hsparen{n!}^{17/5}\hsparen{1+\ln\hsparen{n!}}\dott
\end{equation}}
In the following let $\mathfrak E=\hsbrackets{1-2^{-49/100}}^{-1}\mathfrak C$,
$c=10^9\hsparen{147^{22/5}}\hsparen{\varrho!+1+\mathfrak E^{100/49}}^{343/100}$
and let $K\colon\hsopenclosed{0,1}\to\N$ and $N\colon\hsopenclosed{0,1}\to\N$ satisfy for all $\varepsilon\in\hsopenclosed{0,1}$ that
\begin{equation}\llabel{eq:explicit:accuracy-index}
 K\hsparen{\varepsilon}=\max\hsset[\Bigg]{\varrho!,\hsceil[\Bigg]{\hsparen[\bigg]{\frac{\mathfrak E}{\varepsilon}}^{100/49}}}\qquad\text{and}\qquad
 N\hsparen{\varepsilon}=\min\hsset{m\in\N\colon m!\ge K\hsparen{\varepsilon}}\ifnocf.
\end{equation}
\cfload[.]
\startnewargseq
\argument{
 \lref{factorial-threshold}; \lref{eq:explicit:accuracy-index};
 the fact that for all $m\in\N$, $s\in\hsparen{0,\infty}$ it holds that $\hsparen{m!\ge\hsceil{s}}\Leftrightarrow\hsparen{m!\ge s}$;
 the fact that for all $\varepsilon,\delta\in\hsopenclosed{0,1}$ with $\varepsilon\le\delta$ it holds that
 $K\hsparen{\varepsilon}\ge K\hsparen{\delta}$ and
 $\hsset{m\in\N\colon m!\ge K\hsparen{\varepsilon}}\subseteq\hsset{m\in\N\colon m!\ge K\hsparen{\delta}}$;
}{that $\varrho\ge2$, that $\mathfrak E\ge1$, that $c\ge1$, that $N$ is nonincreasing,
and that \cref{cor:cost:autonomous-explicit.index} holds\dott}
\startnewargseq
\argument{
 \lref{eq:explicit:finite-error}; \lref{median-measurability}; \lref{eq:explicit:accuracy-index};
 the fact that for all $n,M\in\N$ with $n\ge M$ it holds that $n!\ge2^{n-M}M!$;
}{that for all $d,M\in\N$, $x\in\R^d$, $\varepsilon\in\hsopenclosed{0,1}$ with $M=N\hsparen{\varepsilon}$ it holds that
\begin{equation}\llabel{eq:cost:factorial-error-sum}
 \textstyle\sum_{n=M}^{\infty}\LpNorm{\mathbb{U}_{d,n}^x-u_d\hsparen{T,x}}_{L^2\hsparen{\Prob;\R}}
 \le \mathfrak C\sum_{n=M}^{\infty}\hsparen{n!}^{-49/100}
 \le\mathfrak E\hsparen{M!}^{-49/100}\le\varepsilon\dott
\end{equation}}
\argument{
 the fact that for all $M,m\in\N$ with $m\le M$ it holds that $m!\le2^{m-M}M!$;
}{that for all $M\in\N$ it holds that
\begin{equation}\llabel{eq:cost:factorial-work-sum}
 \sum_{m=1}^M\hsparen{m!}^{17/5}\hsparen{1+\ln\hsparen{m!}}
 \le\frac{\hsparen{M!}^{17/5}\hsparen{1+\ln\hsparen{M!}}}{1-2^{-17/5}}\dott
\end{equation}}
\argument{
 \lref{factorial-threshold}; \lref{eq:explicit:accuracy-index};
 the fact that for all $m\in\N$ it holds that $m!\ge2^{m-1}$ and $\ln m\le m-1$;
}{that for all $\varepsilon\in\hsopenclosed{0,1}$, $M,k\in\N$ with $M=N\hsparen{\varepsilon}$ and $k=K\hsparen{\varepsilon}$
it holds that
\begin{equation}\llabel{index-growth}
 M\ge2,\qquad 2^{M-2}\le\hsparen{M-1}!<k\le M!<Mk,\qquad M\le2+\log_2 k\le2\hsparen{1+\ln k},
\end{equation}
\begin{equation}\llabel{target-growth}
 1+\ln\hsparen{M!}\le M+\ln k\le3\hsparen{1+\ln k},
 \qquad\text{and}\qquad k\le\hsparen{\varrho!+1+\mathfrak E^{100/49}}\varepsilon^{-100/49}\dott
\end{equation}}
\argument{
 \lref{eq:explicit:finite-work}; \lref{eq:cost:factorial-work-sum}; \lref{index-growth}; \lref{target-growth};
 the fact that for all $d\in\N$ it holds that $\hsparen{d+1}^2\le4d^2$;
 the fact that $12\hsparen{10^6}\hsparen{2^{17/5}}\le10^9\hsparen{1-2^{-17/5}}$;
}{that for all $d,M,k\in\N$, $\varepsilon\in\hsopenclosed{0,1}$, $x\in\R^d$
with $M=N\hsparen{\varepsilon}$ and $k=K\hsparen{\varepsilon}$ it holds that
\begin{equation}\llabel{work-at-index}
 \begin{aligned}
 \sup_{\omega\in\Omega}\sum_{m=1}^M\work\hsparen{\mathbf S_{d,m}\hsparen{x,\omega}}
 &\le\frac{4\hsparen{10^6}d^2\hsparen{M!}^{17/5}\hsparen{1+\ln\hsparen{M!}}}{1-2^{-17/5}}\\
 &\le10^9d^2k^{17/5}\hsparen{1+\ln k}^{22/5}\dott
 \end{aligned}
\end{equation}}
\argument{
 \lref{index-growth}; \lref{target-growth}; \lref{work-at-index};
 the fact that for all $k\in\N$ it holds that
 $1+\ln k\le1+\int_1^k t^{3/440-1}\dd t=1+\hsparen{440/3}\hsparen{k^{3/440}-1}\le147k^{3/440}$;
 the fact that $17/5+\hsparen{22/5}\hsparen{3/440}=343/100$ and $\hsparen{343/100}\hsparen{100/49}=7$;
}{that for all $d,k\in\N$, $\varepsilon\in\hsopenclosed{0,1}$, $x\in\R^d$ with $k=K\hsparen{\varepsilon}$ it holds that
\begin{equation}\llabel{eq:cost:factorial-work-final}
 \sup_{\omega\in\Omega}\sum_{m=1}^{N\hsparen{\varepsilon}}\work\hsparen{\mathbf S_{d,m}\hsparen{x,\omega}}
 \le10^9\hsparen{147^{22/5}}d^2k^{343/100}
 \le cd^2\varepsilon^{-7}\dott
\end{equation}}
\argument{
 \cref{cor:cost:autonomous-explicit.evaluation};
 \lref{auxiliary-median-run}; \lref{median-trace};
 \lref{eq:cost:factorial-error-sum}; \lref{eq:cost:factorial-work-final};
}{\cref{cor:cost:autonomous-explicit.error,cor:cost:autonomous-explicit.work}\dott}
\end{aproof}

\begingroup
\setlength{\parindent}{0pt}\setlength{\parskip}{2pt}
\setlength{\jot}{1pt}
\setlength{\abovedisplayskip}{4pt plus 2pt minus 1pt}
\setlength{\belowdisplayskip}{4pt plus 2pt minus 1pt}
\setlength{\abovedisplayshortskip}{4pt plus 2pt minus 1pt}
\setlength{\belowdisplayshortskip}{5pt plus 2pt minus 1pt}
\begin{athm}{theorem}{thm:cost:explicit}
Assume \cref{set:cost:work}, let $T,\kappa,L_0,L_1,\mathfrak{r},\mathfrak{R}\in\hsparen{0,\infty}$ satisfy
$\mathfrak{r}\ge1+e^{L_0T}(T+2)\kappa$ and
$\mathfrak{R}\ge1+2\kappa+(2T+1)(\kappa+2\mathfrak{r}L_0)$,
for every $d\in\N$ let
$u_d=\hsparen{u_d\hsparen{t,x}}_{\hsparen{t,x}\in\hsbrackets{0,T}\times\R^d}
\in C^{1,2}\hsparen{\hsbrackets{0,T}\times\R^d,\R}$
be bounded, let $F_d\in C^1(\R^{d+1},\R)$,
$\rho_d,f_d\in C(\R^{d+1},\R)$, $\psi_d\in C(\R^{d+1},\R^{d+1})$
satisfy for all $i\in\{0,1\}$, $t\in[0,T]$, $x,y\in\R^d$, $a,v,w\in\R^{d+1}$
with $\max\{\abs v,\abs w\}\le2\mathfrak{r}$ that
\begin{equation}\llabel{eq:explicit:pde}
 \hsparen{\partial_tu_d}\hsparen{t,x}=\hsparen{\Delta_xu_d}\hsparen{t,x}
 +F_d\bigl(u_d(t,x),\hsparen{\nabla_xu_d}\hsparen{t,x}\bigr),\quad
 \psi_d(a)=a\min\{1,2(1+\mathfrak{R}^{-2}\abs a^2)^{-1}\},
\end{equation}
\begin{equation}\llabel{eq:explicit:data}
 |u_d(0,x)-u_d(0,y)|+|\hsparen{\nabla^i F_d}\hsparen{v}-\hsparen{\nabla^i F_d}\hsparen{w}|
 \le \kappa|x-y|+L_i|v-w|,
\end{equation}
\begin{equation}\llabel{eq:explicit:cutoff}
 |u_d(0,x)|+|F_d(0)|\le \kappa,\qquad
 f_d(a)=\bigl(1-10(\rho_d(a))^3+15(\rho_d(a))^4-6(\rho_d(a))^5\bigr)F_d(a),
\end{equation}
and $\rho_d(a)=\max\bigl\{0,\min\{1,3^{-1}(\mathfrak{r}^{-2}\abs a^2-1)\}\bigr\}$,
for every $n\in\N$ let $\nu_n=\max\hsset{j\in\N\colon j!\le n}$,
$\chi_n=\hsceil{\hsparen{\nu_n}^{5/4}}$, $q_n=1/2-1/\hsparen{64\nu_n}$,
$h_n=\min\hsset{a\in\hsset{1,3,5,\ldots}\colon 2^a\ge n^2}$,
let $\Theta=\bigcup_{k=1}^{\infty}\hsparen{\N_0}^k$, let
$(\Omega,\mathcal F,\Prob)$ be a probability space,
let $G_d^\theta\colon\Omega\to\R^d\backslash\{0\}$, $(\theta,d)\in\Theta\times\N$,
be independent standard normal \RVs, let $R^\theta\colon\Omega\to(0,1)$,
$\theta\in\Theta$, be \iid\ uniform \RVs,
assume that $(G_d^\theta)_{(\theta,d)\in\Theta\times\N}$ and
$(R^\theta)_{\theta\in\Theta}$ are independent,
for every $d,n,m\in\N$, $\varphi\in C(\R^m,\R)$ let
$\mathcal O_{d,n}^{\varphi}\colon\R^m\times\R^m\to\R^{m+1}$ satisfy
for all $v,w\in\R^m$ that
\begin{equation}\llabel{eq:explicit:observation}
 \mathcal O_{d,n}^{\varphi}(v,w)=2^{-1}{\textstyle\sum\nolimits_{z\in\{-1,1\}}}
 \varphi\bigl(v+\tfrac{zw}{n(d+1)}\bigr)\bigl(1,zn(d+1)w\bigr),
\end{equation}
for every $d\in\N$, $a\in\N\cap[1,d+1]$,
$v=(v_1,\ldots,v_{d+1})\in\R^{d+1}$ let $\coord{v}{a}=v_a$ and
$\tail{v}=(v_2,v_3,\ldots,v_{d+1})$,
for every $d,n,i\in\N$, $\ell\in\hsset{0,1}$, $\theta\in\Theta$,
$\tau\in\R$, $x\in\R^d$, $z\in\R^{d+1}$ let
$a_{d,n,i}^{\theta,\ell}(z)\colon\Omega\to\R^{\ell d+1}$,
$\mathcal A_{d,n}^\theta(x)\colon\Omega\to\R^{d+1}$,
$\mathcal H_{d,n}^\theta(z)\colon\Omega\to\R^{2d+1}$,
$L_{n,i}^\theta\colon\Omega\to\mathbb Z$,
$\alpha^\theta,\beta^\theta\colon\Omega\to\R$, and
$X_{\tau,x}^\theta\colon\Omega\to\R^{d+1}$ satisfy
\begin{equation}\llabel{eq:explicit:observations}
 \mathcal A_{d,n}^\theta(x)=(2d)^{-1}{\textstyle\sum\nolimits_{i=1}^{2d}}\mathcal O_{d,n}^{u_d(0,\,\cdot\,)}(x,G_d^{(2,i,\theta)}),\quad
 (a_{d,n,i}^{\theta,0}(z),a_{d,n,i}^{\theta,1}(z))=\mathcal O_{d,n}^{f_d}(\psi_d(z),G_{d+1}^{(3,i,\theta)}),
\end{equation}
\begin{equation}\llabel{eq:explicit:coefficient-map}
 \mathcal H_{d,n}^\theta(z)=(2d)^{-1}{\textstyle\sum\nolimits_{i=1}^{2d}}
 \bigl(\tail{a_{d,n,i}^{\theta,1}(z)},
 a_{d,n,i}^{\theta,0}(z)-\langle\tail{\psi_d(z)},\tail{a_{d,n,i}^{\theta,1}(z)}\rangle,
 \tail{\psi_d(z)}\coord{a_{d,n,i}^{\theta,1}(z)}{1}\bigr),
\end{equation}
\begin{equation}\llabel{eq:explicit:time}
 L_{n,i}^\theta=\min\bigl(\{a\in\N_0\colon R^{(i,a,\theta)}>q_n\}\cup\{\lceil n^{17/5}\rceil+1\}\bigr),
\end{equation}
\begin{equation}\llabel{eq:explicit:angles}
 (\alpha^\theta,\beta^\theta)=|G_2^{(4,\theta)}|^{-2}
 \bigl(\bigl|(\coord{G_2^{(4,\theta)}}{1})^2
 -(\coord{G_2^{(4,\theta)}}{2})^2\bigr|,
 2\bigl|\coord{G_2^{(4,\theta)}}{1}\coord{G_2^{(4,\theta)}}{2}\bigr|\bigr),
\end{equation}
and $X_{\tau,x}^\theta=\bigl(\tau\alpha^\theta,x+\sqrt2\tau\beta^\theta G_d^{(1,\theta)}\bigr)$,
for every $d,n\in\N$, $j,\ell\in\mathbb Z$, $\theta\in\Theta$ let
$\mathcal B_{d,n,j}^{\theta,\ell}\colon\R^{2d+1}\times\Omega\to\R^{d+\min\{1,|\ell|\}}$
and $P_{d,n,j,\ell}^\theta\colon\R^{d+1}\times\Omega\to\R^{2d+1}$,
assume for all $d,n,j\in\N$, $\ell\in\N_0$, $k\in\{0,1\}$, $\theta\in\Theta$,
$\tau\in\R$, $x,e\in\R^d$ that
$\mathcal B_{d,n,0}^{\theta,1+k}(\tau,x,e)=0$,
$P_{d,n,j,-\ell-1}^\theta(\tau,x)=0$, and
\begin{equation}\llabel{eq:explicit:empirical-coefficients}
 P_{d,n,j,\ell}^\theta(\tau,x)
  =2^{-\ell}{\textstyle\sum\nolimits_{i=1}^{2^\ell}}\mathcal H_{d,n}^{(\theta,0,i)}\!
                 \bigl(2^{-\ell}{\textstyle\sum\nolimits_{a=1}^{2^\ell}}\mathcal B_{d,n,j-1}^{(\theta,1,a),1}(\tau,x,0)\bigr),
\end{equation}
\begin{equation}\llabel{eq:explicit:coefficients}
 (\mathcal B_{d,n,j}^{\theta,0}(\tau,x,e),\mathcal B_{d,n,j}^{\theta,-1}(\tau,x,e))
 ={\textstyle\sum\limits_{i=1}^{\chi_n}}{\textstyle\sum\limits_{z=0}^1}
 (-1)^z(q_n)^{-L_{n,i}^{(\theta,1)}}(\chi_n(1-q_n))^{-1}
 P_{d,n,j,L_{n,i}^{(\theta,1)}-z}^{(\theta,1,2+z,i)}
       \bigl(X_{\tau,x}^\theta\bigr),
\end{equation}
\begin{equation}\llabel{eq:explicit:state-recursion}
\begin{aligned}
 &(\sqrt2)^k \mathcal B_{d,n,j}^{\theta,1+k}(\tau,x,e)
  =\bigl(\langle e,G_d^{(0,\theta)}\rangle\bigr)^k
       \mathcal A_{d,n}^{(\theta,0)}(x+\sqrt2\tau G_d^{(0,\theta)})
       \\&+\pi\tau(\beta^\theta)^{1-k}\bigl(\langle e,G_d^{(1,\theta)}\rangle\bigr)^k
       \Bigl[\tau\alpha^\theta \mathcal B_{d,n,j}^{\theta,-1}(\tau,x,0)
       +\mathcal B_{d,n,j-1}^{(\theta,2),2}
          \bigl(X_{\tau,x}^\theta,\mathcal B_{d,n,j}^{\theta,0}(\tau,x,0)\bigr)\Bigr],
\end{aligned}
\end{equation}

for every $\theta\in\Theta$, $n\in\N$ let
$\mathsf W_{n,j}^\theta\colon\Omega\to\mathbb Z$, $j\in\mathbb Z$,
satisfy for all $j\in\mathbb Z$ that
\begingroup
\thinmuskip=1mu\medmuskip=1mu\thickmuskip=2mu
\begin{equation}\llabel{eq:explicit:charge-recursion}
 \mathsf W_{n,j}^\theta=
 \Biggl[\min\Biggl\{\lceil n^{17/5}\rceil,
 \mathsf W_{n,j-1}^{(\theta,2)}
 +\!\!{\textstyle\sum\limits_{i=1}^{\chi_n}}\Biggl[
 2^{3+L_{n,i}^{(\theta,1)}}
 +\!\!{\textstyle\sum\limits_{s=2}^3}{\textstyle\sum\limits_{a=1}^{\lfloor2^{L_{n,i}^{(\theta,1)}+2-s}\rfloor}}
 \mathsf W_{n,j-1}^{(\theta,1,s,i,1,a)}\Biggr]\Biggr\}+1\Biggr]
 \mathbf1_{\N}(j),
\end{equation}
\endgroup
for every $d,n\in\N$, $x\in\R^d$ let
$U_n^{\mu,x}\colon\Omega\to\R$, $\mu\in\N_0$,
satisfy for all $\mu\in\N$ that
$U_n^{0,x}=\operatorname{median}\hsparen{U_{n!}^{1,x},U_{n!}^{2,x},\ldots,U_{n!}^{h_{n!},x}}$
and
\begingroup
\renewcommand{\coord}[2]{\bigl[#1\bigr]_{#2}}
\begin{equation}\llabel{eq:explicit:output}
 U_n^{\mu,x}=
 \Bigl[(\lceil n^{9/8}\rceil)^{-1}
 {\textstyle\sum\nolimits_{i=1}^{\lceil n^{9/8}\rceil}}\coord{\mathcal B_{d,n,\nu_n}^{(\mu,i),1}(\sqrt T,x,0)}{1}\Bigr]
 \mathbf1_{\bigl\{\sum_{i=1}^{\lceil n^{9/8}\rceil}
 \mathsf W_{n,\nu_n}^{(\mu,i)}\le\lceil n^{17/5}\rceil\bigr\}},
\end{equation}
\endgroup
let $\mathcal I=\hsset{1,2}\cup\hsparen{\hsset{3}\times\Theta}
\cup\hsset{\hsparen{r,m,j,\theta}\in\hsset{4}\times\N^2\times\Theta\colon j\le m}$,
for every $d\in\N$, $i\in\mathcal I$ let $k_{\hsparen{d,i}}\in\N_0$,
$D_{\hsparen{d,i}}\in\hsset{\R^d,\R^{d+1},\hsset{\varnothing}}$ satisfy
\begin{equation}\llabel{input-domains}
 \hsparen{k_{\hsparen{d,i}},D_{\hsparen{d,i}}}
 =\begin{cases}
 \hsparen{d,\R^d}&\colon i=1\\
 \hsparen{d+1,\R^{d+1}}&\colon i=2\\
 \hsparen{0,\hsset{\varnothing}}&\colon i\in\mathcal I\backslash\hsset{1,2}
 \end{cases}
\end{equation}
and let $\phi_{\hsparen{d,i}}\colon\Omega\times D_{\hsparen{d,i}}\to\R^1$ satisfy for all $\omega\in\Omega$, $y\in D_{\hsparen{d,i}}$ that
\begin{equation}\llabel{unit-oracles}
 \phi_{\hsparen{d,i}}\hsparen{\omega,y}=
 \begin{cases}
 \hsparen{u_d\hsparen{0,y}}&\colon i=1\\
 \hsparen{F_d\hsparen{y}}&\colon i=2\\
 \hsparen{R^{\coord{i}{2}}\hsparen{\omega}}&\colon i\in\hsset{3}\times\Theta\\
 \hsparen{\coord{G_{\coord{i}{2}}^{\coord{i}{4}}\hsparen{\omega}}{\coord{i}{3}}}
 &\colon i\in\hsset{4}\times\N^2\times\Theta,
 \end{cases}
\end{equation}
and for every $d\in\N$ let
$\mathfrak D_d=\hsparen{k_{\hsparen{d,i}},1,D_{\hsparen{d,i}},\phi_{\hsparen{d,i}},
\hsparen{\Omega\times D_{\hsparen{d,i}}\ni\hsparen{\omega,y}\mapsto1\in\hsbrackets{0,\infty}}}_{i\in\mathcal I}$ \cfload.
Then there exist $c\in\hsclosedopen{1,\infty}$ and a non-increasing $N\colon\hsopenclosed{0,1}\to\N$
such that for all $d\in\N$ there exist
$\mathcal T_{d,n}\in\hsset{\mathcal V\in\programspace\hsparen{\Omega,\mathfrak D_d,1}\colon\coord{\mathcal V}{3}\ge d}$, $n\in\N$, and
$\mathbf S_{d,n}\colon\R^d\times\Omega\to\mathsf{Trace}\backslash\hsset{\infty}$, $n\in\N$,
such that
\begin{enumerate}[label=(\roman*)]
\item\llabel{evaluation} for all $n,m\in\N$, $x\in\R^d$, $z\in\R^m$, $\omega\in\Omega$
with $m=\coord{\mathcal T_{d,n}}{3}$ and
$z=x\mathbin{\tupleconcat}\mathop{\tupleconcat}\nolimits_{j=1}^{m-d}\hsparen{0}$
there exists $\hsparen{\ell,p,v,\gamma,t}\in\registerrun\hsparen{\mathcal T_{d,n},z,\omega}$
with $\#\registerrun\hsparen{\mathcal T_{d,n},z,\omega}=1$ such that
$\operatorname{sel}_{m,1}\hsparen{v\hsparen{\ell},\coord{\mathcal T_{d,n}}{6}}=\hsparen{U_n^{0,x}\hsparen{\omega}}$,
$\mathbf S_{d,n}\hsparen{x,\omega}=\mathop{\tupleconcat}\nolimits_{j=1}^{\ell}\hsparen{\gamma\hsparen{j-1}}$, and
\begin{equation}\llabel{operation-count}
 \#\hsset{i\in\N_0\cap\hsclosedopen{0,\ell}\colon t\hsparen{i}\ne0}
 \le\work\hsparen{\mathbf S_{d,n}\hsparen{x,\omega}}
 =\#\hsset{i\in\N_0\cap\hsclosedopen{0,\ell}\colon\gamma\hsparen{i}=1}
\end{equation}
and
\item\llabel{bounds} it holds for all $\varepsilon\in\hsopenclosed{0,1}$, $x\in\R^d$ that
\begin{equation}\llabel{eq:explicit:guarantee}
 \textstyle\sum_{n=N\hsparen{\varepsilon}}^\infty
 \hsparen{\E\hsbrackets{\hsabs{U_n^{0,x}-u_d\hsparen{T,x}}^2}}^{1/2}\le\varepsilon
 \quad\text{and}\quad
 \sup_{\omega\in\Omega}\sum_{n=1}^{N\hsparen{\varepsilon}}
 \work\hsparen{\mathbf S_{d,n}\hsparen{x,\omega}}\le cd^2\varepsilon^{-7}.
\end{equation}
\end{enumerate}
\cfout
\end{athm}
\endgroup

\begingroup
\begin{aproof}
\argument{
 \lref{eq:explicit:data};
 the fact that for all $d\in\N$ it holds that $\nabla^0 F_d=F_d$ and $\nabla^1 F_d=\grad{F_d}$;
}{that for all $d\in\N$, $x,y\in\R^d$, $v,w\in\R^{d+1}$ with
$\max\hsset{\hsabs{v},\hsabs{w}}\le2\mathfrak r$ it holds that
$\hsabs{u_d\hsparen{0,x}-u_d\hsparen{0,y}}\le\kappa\hsabs{x-y}$,
$\hsabs{F_d\hsparen{v}-F_d\hsparen{w}}\le L_0\hsabs{v-w}$, and
\begin{equation}\llabel{separate-bounds}
 \hsabs{\hsparen{\grad{F_d}}\hsparen{v}-\hsparen{\grad{F_d}}\hsparen{w}}\le L_1\hsabs{v-w}\dott
\end{equation}}
\argument{
 \lref{eq:explicit:pde};
 the assumption that for all $d\in\N$, $z\in\R^{d+1}$ it holds that
 $\rho_d\hsparen{z}=\max\hsset{0,\min\hsset{1,3^{-1}\hsparen{\mathfrak r^{-2}\hsabs{z}^2-1}}}$;
}{that for all $d\in\N$, $z\in\R^{d+1}$ it holds that
\begin{equation}\llabel{cutoff-and-clamp}
 \rho_d\hsparen{z}=\clip_{0,1}\hsparen[\Bigg]{\frac{\hsabs{z}^2-\mathfrak r^2}{3\mathfrak r^2}}
 \qquad\text{and}\qquad
 \psi_d\hsparen{z}=z\min\hsset[\Bigg]{1,\frac{2\mathfrak R^2}{\mathfrak R^2+\hsabs{z}^2}}\dott
\end{equation}}
\argument{
 \lref{eq:explicit:observations};
 the fact that for all $d\in\N$, $v\in\R^{d+1}$ it holds that
 $v=\hsparen{\coord{v}{1},\tail{v}}$;
}{that for all $d,n,i\in\N$, $\theta\in\Theta$, $z\in\R^{d+1}$ it holds that
\begin{equation}\llabel{observation-components}
 \hsparen{\coord{a_{d,n,i}^{\theta,0}\hsparen{z}}{1},
 \coord{a_{d,n,i}^{\theta,1}\hsparen{z}}{1},\tail{a_{d,n,i}^{\theta,1}\hsparen{z}}}
 =\mathcal O_{d,n}^{f_d}\hsparen{\psi_d\hsparen{z},G_{d+1}^{\hsparen{3,i}\mathbin{\tupleconcat}\theta}}\dott
\end{equation}}
\argument{
 \lref{eq:explicit:time};
 the assumption that for all $n\in\N$ it holds that
 $\chi_n=\hsceil{\hsparen{\nu_n}^{5/4}}$ and $q_n=1/2-1/\hsparen{64\nu_n}$;
}{that for all $n,i\in\N$, $\theta\in\Theta$, $\ell\in\N_0$ it holds that
\begin{equation}\llabel{level-test}
 L_{n,i}^\theta
 =\min\hsparen[\big]{\hsset{j\in\N_0\colon64\nu_n R^{\hsparen{i,j}\mathbin{\tupleconcat}\theta}>32\nu_n-1}
 \cup\hsset{\hsceil{n^{17/5}}+1}}\in\hsparen{\N_0}^\Omega
\end{equation}
and
\begin{equation}\llabel{level-weight}
 \frac{\hsparen{q_n}^{-\ell}}{\chi_n\hsparen{1-q_n}}
 =\frac{64\nu_n}{\hsparen{32\nu_n+1}\hsceil{\hsparen{\nu_n}^{5/4}}}
 \hsparen[\Bigg]{\frac{64\nu_n}{32\nu_n-1}}^\ell\dott
\end{equation}}
We claim that for all $j\in\N_0$, $n\in\N$, $\theta\in\Theta$ it holds that
\begin{equation}\llabel{charge-range}
 \mathsf W_{n,-j}^\theta=0
 \qquad\text{and}\qquad
 \mathsf W_{n,j}^\theta\in\hsparen{\N_0\cap\hsbrackets{0,\hsceil{n^{17/5}}+1}}^\Omega.
\end{equation}
We now prove \lref{charge-range} by induction on $j\in\N_0$.
For the base case $j=0$:
\startnewargseq
\argument{
 \lref{eq:explicit:charge-recursion};
}{that for all $n\in\N$, $\theta\in\Theta$ it holds that
\begin{equation}\llabel{charge-zero}
 \mathsf W_{n,0}^\theta=0\dott
\end{equation}}
This proves \lref{charge-range} in the base case $j=0$.
For the induction step we assume that there exists $\ell\in\N_0$ which satisfies for all
$n\in\N$, $\theta\in\Theta$ that
\begin{equation}\llabel{charge-hypothesis}
 \mathsf W_{n,-\ell}^\theta=0
 \qquad\text{and}\qquad
 \mathsf W_{n,\ell}^\theta\in\hsparen{\N_0\cap\hsbrackets{0,\hsceil{n^{17/5}}+1}}^\Omega.
\end{equation}
\startnewargseq
\argument{
 \lref{eq:explicit:charge-recursion}; \lref{level-test}; \lref{charge-hypothesis};
 the fact that for all $n\in\N$, $j\in\N_0$ it holds that
 $1\le1+\min\hsset{\hsceil{n^{17/5}},j}\le\hsceil{n^{17/5}}+1$;
}{that for all $n\in\N$, $\theta\in\Theta$ it holds that
\begin{equation}\llabel{charge-successor}
 \mathsf W_{n,-\ell-1}^\theta=0
 \qquad\text{and}\qquad
 \mathsf W_{n,\ell+1}^\theta\in\hsparen{\N\cap\hsbrackets{1,\hsceil{n^{17/5}}+1}}^\Omega\dott
\end{equation}}
\startnewargseq
\argument{
 \lref{charge-zero}; \lref{charge-successor}; induction;
}{\lref{charge-range}\dott}

\startnewargseq
\argument{
 \lref{eq:explicit:output}; \lref{charge-range};
}{that for all $d,n,\mu\in\N$, $x\in\R^d$ it holds that
\begin{equation}\llabel{block-output}
 \textstyle U_n^{\mu,x}=\frac{1}{\hsceil{n^{9/8}}}
 \hsbrackets[\Big]{\sum_{i=1}^{\hsceil{n^{9/8}}}
 \coord{\mathcal B_{d,n,\nu_n}^{\hsparen{\mu,i},1}\hsparen{\sqrt T,x,0}}{1}}
 \mathbf1_{\hsbrackets{0,\hsceil{n^{17/5}}}}\hsparen[\Big]{\sum_{i=1}^{\hsceil{n^{9/8}}}\mathsf W_{n,\nu_n}^{\hsparen{\mu,i}}}\dott
\end{equation}}
\argument{
 the assumption that for all $n\in\N$ it holds that
 $h_n=\min\hsset{j\in\hsset{1,3,5,\ldots}\colon2^j\ge n^2}$;
 the assumption that for all $d,n\in\N$, $x\in\R^d$ it holds that
 $U_n^{0,x}=\operatorname{median}\hsparen{U_{n!}^{1,x},U_{n!}^{2,x},\ldots,U_{n!}^{h_{n!},x}}$;
 the fact that for all $k\in\N$, $y=\hsparen{y_1,\ldots,y_{2k-1}}\in\R^{2k-1}$ it holds that
 $\operatorname{median}\hsparen{y}=\min_{J\subseteq\N\cap\hsbrackets{1,2k-1},\,\#J=k}\max_{i\in J}y_i$;
}{that for all $d,n\in\N$, $x\in\R^d$ it holds that
\begin{equation}\llabel{median-output}
 U_n^{0,x}=
 \min_{J\subseteq\N\cap\hsbrackets{1,h_{n!}},\,2\hsparen{\#J}=h_{n!}+1}
 \max_{\mu\in J}U_{n!}^{\mu,x}\dott
\end{equation}}
\setlength{\rightskip}{0pt plus 1fil}%
\startnewargseq
\argument{
 \lref{eq:explicit:pde}; \lref{eq:explicit:cutoff}; \lref{eq:explicit:observation};
 \lref{eq:explicit:observations}; \lref{eq:explicit:coefficient-map}; \lref{eq:explicit:angles};
 \lref{eq:explicit:empirical-coefficients}; \lref{eq:explicit:coefficients}; \lref{eq:explicit:state-recursion};
 \lref{eq:explicit:charge-recursion}; \lref{input-domains}; \lref{unit-oracles};
 \lref{separate-bounds}; \lref{cutoff-and-clamp};
 \lref{observation-components}; \lref{level-test}; \lref{level-weight}; \lref{charge-range};
 \lref{block-output}; \lref{median-output};
 the assumption that $\mathfrak r\ge1+e^{L_0T}\hsparen{T+2}\kappa$ and
 $\mathfrak R\ge1+2\kappa+\hsparen{2T+1}\hsparen{\kappa+2\mathfrak rL_0}$;
 the assumption that for all $n\in\N$ it holds that
 $\nu_n=\max\hsset{j\in\N\colon j!\le n}$,
 $\chi_n=\hsceil{\hsparen{\nu_n}^{5/4}}$, and
 $h_n=\min\hsset{j\in\hsset{1,3,5,\ldots}\colon2^j\ge n^2}$;
 the assumption that for all $d\in\N$, $\theta\in\Theta$ it holds that
 $\hsparen{G_d^\theta}_*\hsparen{\Prob}=\mathcal N\hsparen{0,1}^{\otimes d}\big|_{\mathcal B\hsparen{\R^d\backslash\hsset{0}}}$
 and $\hsparen{R^\theta}_*\hsparen{\Prob}=\operatorname{Unif}\hsparen{\hsparen{0,1}}$;
 the assumption that $G_d^\theta$, $\hsparen{\theta,d}\in\Theta\times\N$, are independent;
 the assumption that $R^\theta$, $\theta\in\Theta$, are independent;
 the assumption that $\hsparen{G_d^\theta}_{\hsparen{\theta,d}\in\Theta\times\N}$
 and $\hsparen{R^\theta}_{\theta\in\Theta}$ are independent;
 the assumption that for all $d\in\N$, $\theta\in\Theta$, $\tau\in\R$, $x\in\R^d$ it holds that
 $X_{\tau,x}^\theta=\hsparen{\tau\alpha^\theta,x+\sqrt2\tau\beta^\theta G_d^{\hsparen{1}\mathbin{\tupleconcat}\theta}}$;
 the assumption that for all $d,n,j\in\N$, $\ell\in\N_0$, $k\in\hsset{0,1}$, $\theta\in\Theta$ it holds that
 $\mathcal B_{d,n,0}^{\theta,1+k}=0$ and $P_{d,n,j,-\ell-1}^\theta=0$;
 the assumption that for all $d\in\N$ it holds that $u_d$ is bounded,
 $u_d\in C^{1,2}\hsparen{\hsbrackets{0,T}\times\R^d,\R}$, $F_d\in C^1\hsparen{\R^{d+1},\R}$,
 $\rho_d,f_d\in C\hsparen{\R^{d+1},\R}$, and $\psi_d\in C\hsparen{\R^{d+1},\R^{d+1}}$;
 \cref{cor:cost:autonomous-explicit.error,cor:cost:autonomous-explicit.work} in \cref{cor:cost:autonomous-explicit}
 (applied with $T\curvearrowleft T$, $L_1\curvearrowleft\kappa$, $L_2\curvearrowleft L_0$, $L_3\curvearrowleft L_1$,
 $\mathfrak r\curvearrowleft\mathfrak r$, $\mathfrak R\curvearrowleft\mathfrak R$,
 $\hsparen{u_d,F_d,\varphi_d,f_d,\psi_d}_{d\in\N}\curvearrowleft
 \hsparen{u_d,F_d,\rho_d,f_d,\psi_d}_{d\in\N}$,
 $\hsparen{\nu_n,\chi_n}_{n\in\N}\curvearrowleft\hsparen{\nu_n,h_n}_{n\in\N}$,
 $\Theta\curvearrowleft\Theta$, $\hsparen{\Omega,\mathcal F,\Prob}\curvearrowleft\hsparen{\Omega,\mathcal F,\Prob}$,
 $\hsparen{\xi_d^\theta}_{d\in\N,\,\theta\in\Theta}\curvearrowleft
 \hsparen{G_d^\theta}_{d\in\N,\,\theta\in\Theta}$,
 $\hsparen{\Phi_{d,n,m}^{g}}_{d,n,m\in\N,\,g\in C\hsparen{\R^m,\R}}\allowbreak\curvearrowleft\allowbreak
 \hsparen{\mathcal O_{d,n}^{g}}_{d,n,m\in\N,\,g\in C\hsparen{\R^m,\R}}$,
 $\hsparen{\mathsf a_{d,n,i}^\theta\hsparen{z},\allowbreak\mathsf b_{d,n,i}^\theta\hsparen{z},\allowbreak\mathsf c_{d,n,i}^\theta\hsparen{z}}_{d,n,i\in\N,\,\theta\in\Theta,\,z\in\R^{d+1}}
 \allowbreak\curvearrowleft\allowbreak
 \hsparen{\coord{a_{d,n,i}^{\theta,0}\hsparen{z}}{1},\allowbreak\coord{a_{d,n,i}^{\theta,1}\hsparen{z}}{1},\allowbreak
 \tail{a_{d,n,i}^{\theta,1}\hsparen{z}}}_{d,n,i\in\N,\,\theta\in\Theta,\,z\in\R^{d+1}}$,
 $\hsparen{\mathcal A_{d,n}^\theta,\mathcal H_{d,n}^\theta}_{d,n\in\N,\,\theta\in\Theta}\allowbreak\curvearrowleft\allowbreak
 \hsparen{\mathcal A_{d,n}^\theta,\mathcal H_{d,n}^\theta}_{d,n\in\N,\,\theta\in\Theta}$,
 $\hsparen{\Psi_{n,i}^\theta}_{n,i\in\N,\,\theta\in\Theta}\curvearrowleft
 \hsparen{L_{n,i}^\theta}_{n,i\in\N,\,\theta\in\Theta}$,
 $\hsparen{R^\theta,\alpha^\theta,\beta^\theta}_{\theta\in\Theta}\curvearrowleft
 \hsparen{R^\theta,\alpha^\theta,\beta^\theta}_{\theta\in\Theta}$,
 $\hsparen{X_d^\theta\hsparen{\tau,x}}_{d\in\N,\,\theta\in\Theta,\,\tau\in\R,\,x\in\R^d}\allowbreak\curvearrowleft\allowbreak
 \hsparen{X_{\tau,x}^\theta}_{d\in\N,\,\theta\in\Theta,\,\tau\in\R,\,x\in\R^d}$,
 $\hsparen{\mathsf W_{n,j}^\theta}_{n\in\N,\,j\in\mathbb Z,\,\theta\in\Theta}\allowbreak\curvearrowleft\allowbreak
 \hsparen{\mathsf W_{n,j}^\theta}_{n\in\N,\,j\in\mathbb Z,\,\theta\in\Theta}$,
 $\hsparen{\mathsf B_{d,n,j}^{\theta,\ell},\allowbreak P_{d,n,j,\ell}^\theta}_{d,n\in\N,\,j,\ell\in\mathbb Z,\,\theta\in\Theta}
 \allowbreak\curvearrowleft\allowbreak
 \hsparen{\mathcal B_{d,n,j}^{\theta,\ell},\allowbreak P_{d,n,j,\ell}^\theta}_{d,n\in\N,\,j,\ell\in\mathbb Z,\,\theta\in\Theta}$,
 $\hsparen{U_{d,n}^{\mu,x}}_{d,n,\mu\in\N,\,x\in\R^d}\curvearrowleft\hsparen{U_n^{\mu,x}}_{d,n,\mu\in\N,\,x\in\R^d}$,
 $\Pi\curvearrowleft\mathrm{id}_{\R}$, $\hsparen{\mathbb U_{d,n}^x}_{d,n\in\N,\,x\in\R^d}\curvearrowleft\hsparen{U_n^{0,x}}_{d,n\in\N,\,x\in\R^d}$,
 $\mathcal I\curvearrowleft\mathcal I$,
 $\hsparen{k_{\hsparen{d,i}},D_{\hsparen{d,i}},\phi_{\hsparen{d,i}}}_{d\in\N,\,i\in\mathcal I}
 \allowbreak\curvearrowleft\allowbreak
 \hsparen{k_{\hsparen{d,i}},D_{\hsparen{d,i}},\phi_{\hsparen{d,i}}}_{d\in\N,\,i\in\mathcal I}$,
 $\hsparen{\mathfrak D_d}_{d\in\N}\allowbreak\curvearrowleft\allowbreak\hsparen{\mathfrak D_d}_{d\in\N}$
 in the notation of \cref{cor:cost:autonomous-explicit});
}{\cref{thm:cost:explicit.evaluation,thm:cost:explicit.bounds}\dott}
\end{aproof}
\endgroup

\begingroup
\begin{samepage}
\begin{athm}{theorem}{thm:cost:picard}
Assume \cref{set:cost:explicit} and for every $d,n\in\N$, $x\in\R^d$ let
$U_n^x\colon\Omega\to\R$ satisfy
\begin{equation}\llabel{median}
 U_n^x=\operatorname{median}\hsparen{U_{d,n!}^{1,x},U_{d,n!}^{2,x},\ldots,U_{d,n!}^{\chi_{n!},x}}\ifnocf.
\end{equation}
\cfload[.]
Then there exist $c\in\hsclosedopen{1,\infty}$ and a nonincreasing $N\colon\hsopenclosed{0,1}\to\N$
such that for all $d\in\N$ there exist
$\mathcal T_{d,n}\in\hsset{\mathcal V\in\programspace\hsparen{\Omega,\mathfrak D_d,1}\colon\coord{\mathcal V}{3}\ge d}$, $n\in\N$, and
$\mathbf S_{d,n}\colon\R^d\times\Omega\to\mathsf{Trace}\backslash\hsset{\infty}$, $n\in\N$,
such that
\begin{enumerate}[label=(\roman*)]
\item\llabel{evaluation} for all $n,m\in\N$, $x\in\R^d$, $z\in\R^m$, $\omega\in\Omega$
with $m=\coord{\mathcal T_{d,n}}{3}$ and
$z=x\mathbin{\tupleconcat}\mathop{\tupleconcat}\nolimits_{j=1}^{m-d}\hsparen{0}$
there exists $\hsparen{\ell,p,v,\gamma,t}\in\registerrun\hsparen{\mathcal T_{d,n},z,\omega}$
with $\#\registerrun\hsparen{\mathcal T_{d,n},z,\omega}=1$ such that
$\operatorname{sel}_{m,1}\hsparen{v\hsparen{\ell},\coord{\mathcal T_{d,n}}{6}}=\hsparen{U_n^x\hsparen{\omega}}$,
$\mathbf S_{d,n}\hsparen{x,\omega}=\mathop{\tupleconcat}\nolimits_{j=1}^{\ell}\hsparen{\gamma\hsparen{j-1}}$, and
\begin{equation}\llabel{operation-count}
 \#\hsset{i\in\N_0\cap\hsclosedopen{0,\ell}\colon t\hsparen{i}\ne0}
 \le\work\hsparen{\mathbf S_{d,n}\hsparen{x,\omega}}
 =\#\hsset{i\in\N_0\cap\hsclosedopen{0,\ell}\colon\gamma\hsparen{i}=1}
\end{equation}
and
\item\llabel{bounds} it holds for all $\varepsilon\in\hsopenclosed{0,1}$, $x\in\R^d$ that
\begin{equation}\llabel{eq:intro:picard-guarantee}
 \textstyle\sum_{n=N\hsparen{\varepsilon}}^\infty
 \hsparen{\E\hsbrackets{\hsabs{U_n^x-u_d\hsparen{T,x}}^2}}^{1/2}\le\varepsilon
 \quad\text{and}\quad
 \sup_{\omega\in\Omega}\sum_{n=1}^{N\hsparen{\varepsilon}}
 \work\hsparen{\mathbf S_{d,n}\hsparen{x,\omega}}\le cd^2\varepsilon^{-7}.
\end{equation}
\end{enumerate}
\cfout
\end{athm}
\end{samepage}
\endgroup

\begingroup
\begin{aproof}
\setlength{\rightskip}{0pt plus 2em}%
Throughout this proof for every $n\in\N$ let $q_n=\hsparen{32\nu_n-1}/\hsparen{64\nu_n}$,
for every $d,n,i\in\N$, $\theta\in\Theta$, $\ell\in\hsset{0,1}$ let
$\mathbf a_{d,n,i}^{\theta,\ell}\colon\R^{d+1}\times\Omega\to\R^{\ell d+1}$
satisfy for all $z\in\R^{d+1}$ that
\begin{equation}\llabel{paired-values}
 \mathbf a_{d,n,i}^{\theta,\ell}\hsparen{z}=
 \begin{cases}
 \hsparen{\mathsf a_{d,n,i}^\theta\hsparen{z}}&\colon\ell=0\\
 \hsparen{\mathsf b_{d,n,i}^\theta\hsparen{z},\mathsf c_{d,n,i}^\theta\hsparen{z}}&\colon\ell=1,
 \end{cases}
\end{equation}
and for every $d,n\in\N$, $\mu\in\N_0$, $x\in\R^d$ let
$\mathbf U_{d,n}^{\mu,x}\colon\Omega\to\R$ satisfy
\begin{equation}\llabel{output-family}
 \mathbf U_{d,n}^{\mu,x}=
 \begin{cases}
 U_n^x&\colon\mu=0\\
 U_{d,n}^{\mu,x}&\colon\mu\in\N\ifnocf.
 \end{cases}
\end{equation}
\cfload[.]
\startnewargseq
\argument{
 \cref{set:cost:explicit.eq:cost:scheme:data}; \cref{set:cost:explicit.eq:cost:scheme:lipschitz};
 the fact that for all $d\in\N$ it holds that $\nabla^0F_d=F_d$ and $\nabla^1F_d=\grad{F_d}$;
}{that for all $d\in\N$, $i\in\hsset{0,1}$, $x,y\in\R^d$, $v,w\in\R^{d+1}$
with $\max\hsset{\hsabs{v},\hsabs{w}}\le2\mathfrak r$ it holds that
\begin{equation}\llabel{combined-data}
 \hsabs{u_d\hsparen{0,x}-u_d\hsparen{0,y}}
 +\hsabs{\hsparen{\nabla^i F_d}\hsparen{v}-\hsparen{\nabla^i F_d}\hsparen{w}}
 \le L_1\hsabs{x-y}+L_{i+2}\hsabs{v-w}\dott
\end{equation}}
\argument{
 \cref{set:cost:explicit.eq:cost:scheme:allocations}; \cref{set:cost:explicit.eq:cost:scheme:time};
 the fact that for all $n\in\N$ it holds that $q_n=\hsparen{32\nu_n-1}/\hsparen{64\nu_n}$;
}{that for all $n,i\in\N$, $\theta\in\Theta$, $\ell\in\N_0$ it holds that
$q_n=1/2-1/\hsparen{64\nu_n}$,
$\Psi_{n,i}^\theta=\min\hsparen{\hsset{a\in\N_0\colon R^{\hsparen{i,a}\mathbin{\tupleconcat}\theta}>q_n}
\cup\hsset{\hsceil{n^{17/5}}+1}}$, and
\begin{equation}\llabel{level-weights}
 \frac{q_n^{-\ell}}{\hsceil{\hsparen{\nu_n}^{5/4}}\hsparen{1-q_n}}
 =\frac{64\nu_n}{\hsparen{32\nu_n+1}\hsceil{\hsparen{\nu_n}^{5/4}}}
 \hsparen[\Bigg]{\frac{64\nu_n}{32\nu_n-1}}^\ell\dott
\end{equation}}
\argument{
 \cref{set:cost:explicit.eq:cost:scheme:pde}; \cref{set:cost:explicit.eq:cost:scheme:data};
 \cref{set:cost:explicit.eq:cost:scheme:cutoff}; \cref{set:cost:explicit.eq:cost:scheme:clamp};
 \cref{set:cost:explicit.eq:cost:scheme:allocations}; \cref{set:cost:explicit.seed-marginals};
 \cref{set:cost:explicit.eq:cost:scheme:observation}; \cref{set:cost:explicit.eq:cost:scheme:paired-observation};
 \cref{set:cost:explicit.eq:cost:scheme:observations}; \cref{set:cost:explicit.eq:cost:scheme:coefficient-map};
 \cref{set:cost:explicit.eq:cost:scheme:angles}; \cref{set:cost:explicit.eq:cost:scheme:empirical-coefficients};
 \cref{set:cost:explicit.eq:cost:scheme:coefficients}; \cref{set:cost:explicit.eq:cost:scheme:state-recursion};
 \cref{set:cost:explicit.eq:cost:scheme:charge-recursion}; \cref{set:cost:explicit.eq:cost:scheme:output};
 \cref{set:cost:explicit.oracle-inputs}; \cref{set:cost:explicit.scalar-oracles};
 \lref{median}; \lref{paired-values}; \lref{output-family}; \lref{combined-data}; \lref{level-weights};
 the assumption that $\mathfrak r\ge1+e^{L_2T}\hsparen{T+2}L_1$ and
 $\mathfrak R\ge1+2L_1+\hsparen{2T+1}\hsparen{L_1+2\mathfrak rL_2}$;
 the assumption that for all $d\in\N$ it holds that $u_d$ is bounded,
 $u_d\in C^{1,2}\hsparen{\hsbrackets{0,T}\times\R^d,\R}$, $F_d\in C^1\hsparen{\R^{d+1},\R}$,
 $\varphi_d,f_d\in C\hsparen{\R^{d+1},\R}$, and $\psi_d\in C\hsparen{\R^{d+1},\R^{d+1}}$;
 the assumption that $\xi_d^\theta$, $\hsparen{d,\theta}\in\N\times\Theta$, are independent;
 the assumption that $R^\theta$, $\theta\in\Theta$, are independent;
 the assumption that $\hsparen{\xi_d^\theta}_{\hsparen{d,\theta}\in\N\times\Theta}$
 and $\hsparen{R^\theta}_{\theta\in\Theta}$ are independent;
 the assumption that for all $d\in\N$, $\theta\in\Theta$, $\tau\in\R$, $x\in\R^d$ it holds that
 $X_d^\theta\hsparen{\tau,x}=\hsparen{\tau\alpha^\theta,x+\sqrt2\tau\beta^\theta\xi_d^{\hsparen{1}\mathbin{\tupleconcat}\theta}}$;
 \cref{thm:cost:explicit.evaluation,thm:cost:explicit.bounds} in \cref{thm:cost:explicit}
 (applied with $T\allowbreak\curvearrowleft\allowbreak T$, $\kappa\allowbreak\curvearrowleft\allowbreak L_1$, $L_0\allowbreak\curvearrowleft\allowbreak L_2$, $L_1\allowbreak\curvearrowleft\allowbreak L_3$,
 $\mathfrak r\allowbreak\curvearrowleft\allowbreak \mathfrak r$, $\mathfrak R\allowbreak\curvearrowleft\allowbreak \mathfrak R$,
 $\hsparen{u_d,F_d,\rho_d,f_d,\psi_d}_{d\in\N}\allowbreak\curvearrowleft\allowbreak
 \hsparen{u_d,F_d,\varphi_d,f_d,\psi_d}_{d\in\N}$,
 $\hsparen{\nu_n,\chi_n,q_n,h_n}_{n\in\N}\allowbreak\curvearrowleft\allowbreak
 \hsparen{\nu_n,\hsceil{\hsparen{\nu_n}^{5/4}},q_n,\chi_n}_{n\in\N}$,
 $\Theta\allowbreak\curvearrowleft\allowbreak \Theta$, $\hsparen{\Omega,\mathcal F,\Prob}\allowbreak\curvearrowleft\allowbreak \hsparen{\Omega,\mathcal F,\Prob}$,
 $\hsparen{G_d^\theta}_{\hsparen{\theta,d}\in\Theta\times\N}\allowbreak\curvearrowleft\allowbreak
 \hsparen{\xi_d^\theta}_{\hsparen{\theta,d}\in\Theta\times\N}$,
 $\hsparen{R^\theta}_{\theta\in\Theta}\allowbreak\curvearrowleft\allowbreak \hsparen{R^\theta}_{\theta\in\Theta}$,
 $\hsparen{\mathcal O_{d,n}^{g}}_{d,n,m\in\N,\,g\in C\hsparen{\R^m,\R}}\allowbreak\curvearrowleft\allowbreak
 \hsparen{\Phi_{d,n,m}^{g}}_{d,n,m\in\N,\,g\in C\hsparen{\R^m,\R}}$,
 $\hsparen{a_{d,n,i}^{\theta,\ell}}_{d,n,i\in\N,\,\theta\in\Theta,\,\ell\in\hsset{0,1}}\allowbreak\curvearrowleft\allowbreak
 \hsparen{\mathbf a_{d,n,i}^{\theta,\ell}}_{d,n,i\in\N,\,\theta\in\Theta,\,\ell\in\hsset{0,1}}$,
 $\hsparen{\mathcal A_{d,n}^\theta,\mathcal H_{d,n}^\theta}_{d,n\in\N,\,\theta\in\Theta}\allowbreak\curvearrowleft\allowbreak
 \hsparen{\mathcal A_{d,n}^\theta,\mathcal H_{d,n}^\theta}_{d,n\in\N,\,\theta\in\Theta}$,
 $\hsparen{L_{n,i}^\theta}_{n,i\in\N,\,\theta\in\Theta}\allowbreak\curvearrowleft\allowbreak \hsparen{\Psi_{n,i}^\theta}_{n,i\in\N,\,\theta\in\Theta}$,
 $\hsparen{\alpha^\theta,\beta^\theta}_{\theta\in\Theta}\allowbreak\curvearrowleft\allowbreak \hsparen{\alpha^\theta,\beta^\theta}_{\theta\in\Theta}$,
 $\hsparen{X_{\tau,x}^\theta}_{d\in\N,\,\theta\in\Theta,\,\tau\in\R,\,x\in\R^d}\allowbreak\curvearrowleft\allowbreak
 \hsparen{X_d^\theta\hsparen{\tau,x}}_{d\in\N,\,\theta\in\Theta,\,\tau\in\R,\,x\in\R^d}$,
 $\hsparen{\mathcal B_{d,n,j}^{\theta,\ell},\allowbreak P_{d,n,j,\ell}^\theta}_{d,n\in\N,\,j,\ell\in\mathbb Z,\,\theta\in\Theta}
 \allowbreak\curvearrowleft\allowbreak
 \hsparen{\mathsf B_{d,n,j}^{\theta,\ell},\allowbreak P_{d,n,j,\ell}^\theta}_{d,n\in\N,\,j,\ell\in\mathbb Z,\,\theta\in\Theta}$,
 $\hsparen{\mathsf W_{n,j}^\theta}_{n\in\N,\,j\in\mathbb Z,\,\theta\in\Theta}\allowbreak\curvearrowleft\allowbreak
 \hsparen{\mathsf W_{n,j}^\theta}_{n\in\N,\,j\in\mathbb Z,\,\theta\in\Theta}$,
 $\hsparen{U_n^{\mu,x}}_{d,n\in\N,\,\mu\in\N_0,\,x\in\R^d}\allowbreak\curvearrowleft\allowbreak
 \hsparen{\mathbf U_{d,n}^{\mu,x}}_{d,n\in\N,\,\mu\in\N_0,\,x\in\R^d}$,
 $\mathcal I\allowbreak\curvearrowleft\allowbreak \mathcal I$,
 $\hsparen{k_{\hsparen{d,i}},D_{\hsparen{d,i}},\phi_{\hsparen{d,i}}}_{d\in\N,\,i\in\mathcal I}
 \allowbreak\curvearrowleft\allowbreak
 \hsparen{k_{\hsparen{d,i}},D_{\hsparen{d,i}},\phi_{\hsparen{d,i}}}_{d\in\N,\,i\in\mathcal I}$,
 $\hsparen{\mathfrak D_d}_{d\in\N}\allowbreak\curvearrowleft\allowbreak\hsparen{\mathfrak D_d}_{d\in\N}$
 in the notation of \cref{thm:cost:explicit});
}{\cref{thm:cost:picard.evaluation,thm:cost:picard.bounds}\dott}
\end{aproof}
\endgroup

\subsection{Localization and dissipative equations}

\begin{athm}{corollary}{cor:cost:local}
Assume \cref{set:cost:work}, let $T\in\hsparen{0,\infty}$, $G_0,G_1,\mathfrak r\in\R$,
for every $R\in\R$ let $L_R,K_R\in\R$,
for every $d\in\N$ let $g_d\in C\hsparen{\R^d,\R}$ satisfy for all $x,y\in\R^d$ that
$\hsabs{g_d\hsparen{x}}\le G_0$ and
$\hsabs{g_d\hsparen{x}-g_d\hsparen{y}}\le G_1\hsabs{x-y}$,
let $F_d\in C^1\hsparen{\R^{d+1},\R}$ satisfy for all $R\in\hsclosedopen{1,\infty}$,
$z,w\in\R^{d+1}$ with $\max\hsset{\hsabs{z},\hsabs{w}}\le R$ that
\begin{equation}\llabel{local-bounds}
 \hsabs{F_d\hsparen{0}}\le L_0,\qquad
 \hsabs{\hsparen{\grad{F_d}}\hsparen{z}}\le L_R,\qquad\text{and}\qquad
 \hsabs{\hsparen{\grad{F_d}}\hsparen{z}-\hsparen{\grad{F_d}}\hsparen{w}}\le K_R\hsabs{z-w},
\end{equation}
and let $u_d=\hsparen{u_d\hsparen{t,x}}_{\hsparen{t,x}\in\hsbrackets{0,T}\times\R^d}
\colon\hsbrackets{0,T}\times\R^d\to\R$ be a \mildsolution\ solution of $\hsparen{F_d,g_d}$,
assume for all $d\in\N$, $t\in\hsopenclosed{0,T}$, $x\in\R^d$ that
$\hsabs{\hsparen{u_d\hsparen{t,x},\hsparen{\grad[x]{u_d}}\hsparen{t,x}}}\le\mathfrak r$,
let $\Omega=\hsparen{\R\times\hsbrackets{0,1}}^\N$, $\mathcal S=\mathcal B\hsparen{\Omega}$,
$\Prob=\hsparen{\mathcal N\hsparen{0,1}\otimes\operatorname{Unif}\hsparen{\hsbrackets{0,1}}}^{\otimes\N}$,
for every $d\in\N$ let $D_{\hsparen{d,1}}=\N$, $D_{\hsparen{d,2}}=\N$,
$D_{\hsparen{d,3}}=\R^d$, $D_{\hsparen{d,4}}=\R^{d+1}$,
for every $d\in\N$, $i\in\hsset{1,2,3,4}$ let
$\phi_{\hsparen{d,i}}\colon\Omega\times D_{\hsparen{d,i}}\to\R$ and
$\psi_{\hsparen{d,i}}\colon\Omega\times D_{\hsparen{d,i}}\to\hsset{1}$ be functions,
assume for all $d,m\in\N$, $\omega=\hsparen{\omega_1,\omega_2,\ldots}\in\Omega$,
$x\in\R^d$, $z\in\R^{d+1}$ that
\begin{equation}\llabel{oracles}
 \hsparen{\phi_{\hsparen{d,1}}\hsparen{\omega,m},\phi_{\hsparen{d,2}}\hsparen{\omega,m},
 \phi_{\hsparen{d,3}}\hsparen{\omega,x},\phi_{\hsparen{d,4}}\hsparen{\omega,z}}
 =\coord{\omega}{m}\mathbin{\tupleconcat}\hsparen{g_d\hsparen{x},F_d\hsparen{z}},
\end{equation}
and for every $d\in\N$ let
\begin{equation}\llabel{oracle-dictionary}
 \mathcal D_d=\hsparen[\Bigg]{\begin{aligned}
 &\hsparen{1,1,D_{\hsparen{d,1}},\phi_{\hsparen{d,1}},\psi_{\hsparen{d,1}}},
 \hsparen{1,1,D_{\hsparen{d,2}},\phi_{\hsparen{d,2}},\psi_{\hsparen{d,2}}},\\
 &\hsparen{d,1,D_{\hsparen{d,3}},\phi_{\hsparen{d,3}},\psi_{\hsparen{d,3}}},
 \hsparen{d+1,1,D_{\hsparen{d,4}},\phi_{\hsparen{d,4}},\psi_{\hsparen{d,4}}}
 \end{aligned}}\ifnocf.
\end{equation}
\cfload[.]
Then for all $\theta\in\hsparen{0,1}$, $\eta\in\hsparen{0,\infty}$ there exists
$c\in\hsparen{0,\infty}$ such that for all $d\in\N$, $\varepsilon\in\hsopenclosed{0,1}$
there exist a measurable $\hsparen{U_1,U_2,U_3}\colon\R^d\times\Omega\to\R^3$ and
$\mathcal T_i\in\programspace\hsparen{\Omega,\mathcal D_d,1}$, $i\in\hsset{1,2,3}$,
with $\min_{i\in\hsset{1,2,3}}\coord{\mathcal T_i}{3}\ge d$ such that
\begin{enumerate}[label=(\roman*),noitemsep]
\item\llabel{finite} it holds for all $i\in\hsset{1,2,3}$ that $U_i$ has a \finiteseed,
\item\llabel{error} it holds for all $i\in\hsset{1,2,3}$ that
$\sup_{x\in\R^d}\LpNorm{U_i\hsparen{x}-u_d\hsparen{T,x}}_{L^2\hsparen{\Prob;\R}}\le\varepsilon$, and
\item\llabel{evaluation} for all $x\in\R^d$, $\omega\in\Omega$ there exist
$\hsparen{\ell_i,\mathsf p_i,V_i,\mu_i,\mathsf t_i}\in\registerrun\hsparen{\mathcal T_i,
 x\mathbin{\tupleconcat}\mathop{\tupleconcat}\nolimits_{j=1}^{\coord{\mathcal T_i}{3}-d}\hsparen{0},\omega}$,
$i\in\hsset{1,2,3}$, such that
\begin{enumerate}[label=(\alph*),noitemsep]
\item\llabel{output} it holds for all $i\in\hsset{1,2,3}$ that
$\operatorname{sel}_{\coord{\mathcal T_i}{3},1}\hsparen{V_i\hsparen{\ell_i},\coord{\mathcal T_i}{6}}
=\hsparen{U_i\hsparen{x,\omega}}$,
\item\llabel{calls} it holds for all $i\in\hsset{1,2,3}$ that
$\#\hsset{j\in\N_0\cap\hsclosedopen{0,\ell_i}\colon\mathsf t_i\hsparen{j}\ne0}
\le\work\hsparen{\mathop{\tupleconcat}\nolimits_{j=1}^{\ell_i}\hsparen{\mu_i\hsparen{j-1}}}$,
\item\llabel{fixed} it holds that
$\work\hsparen{\mathop{\tupleconcat}\nolimits_{j=1}^{\ell_1}\hsparen{\mu_1\hsparen{j-1}}}
\le c\hsparen{d+1}^2\varepsilon^{-\hsparen{3\hsparen{2-\theta}/\hsparen{1-\theta}+\eta}}$,
\item\llabel{optimized} it holds that
$\work\hsparen{\mathop{\tupleconcat}\nolimits_{j=1}^{\ell_2}\hsparen{\mu_2\hsparen{j-1}}}
\le c\hsparen{d+1}^2\varepsilon^{-\hsparen{6+\eta}}$, and
\item\llabel{three-halves} it holds that
$\work\hsparen{\mathop{\tupleconcat}\nolimits_{j=1}^{\ell_3}\hsparen{\mu_3\hsparen{j-1}}}
\le c\hsparen{d+1}^2\varepsilon^{-\hsparen{9+\eta}}$.
\end{enumerate}
\end{enumerate}
\cfout
\end{athm}
\begin{aproof}
\csname @cref@compressfalse\endcsname
Throughout this proof for every $d\in\N$ let
$v_d\colon\R^{d+1}\to\R$ and $\varphi_d\colon\R^{d+1}\to\R^{d+1}$ satisfy for all $z\in\R^{d+1}$ that
\begin{equation}\llabel{compression}
 v_d\hsparen{z}=\frac{\max\hsset{0,\hsabs{z}^2-\hsparen{1+\mathfrak r}^2}}{2\hsparen{1+\mathfrak r}^2}
 \qquad\text{and}\qquad
 \varphi_d\hsparen{z}=\frac{z}{1+\hsparen{v_d\hsparen{z}}^2},
\end{equation}
let $\Phi_d\colon\Omega\times\R^{d+1}\to\R$ satisfy for all $z\in\R^{d+1}$ that
$\Phi_d\hsparen{\cdot,z}=\phi_{\hsparen{d,4}}\hsparen{\cdot,\varphi_d\hsparen{z}}$,
and let $\mathfrak D_d=\hsparen{\coord{\mathcal D_d}{1},\coord{\mathcal D_d}{2},\coord{\mathcal D_d}{3},
 \hsparen{d+1,1,\R^{d+1},\Phi_d,\psi_{\hsparen{d,4}}}}$ \cfload.
\startnewargseq
\argument{
 \lref{compression};
 the fact that $\mathfrak r\ge0$;
 \cref{lem:oracle:nonexpansive.regularity,lem:oracle:nonexpansive.identity,lem:oracle:nonexpansive.bounds}
 in \cref{lem:oracle:nonexpansive} (applied for every $d\in\N$ with $m\curvearrowleft d+1$,
 $R\curvearrowleft1+\mathfrak r$, $v\curvearrowleft v_d$, $\varphi\curvearrowleft\varphi_d$
 in the notation of \cref{lem:oracle:nonexpansive});
}{that for all $d\in\N$, $z\in\R^{d+1}$ with $\hsabs{z}\le1+\mathfrak r$ it holds that
$\varphi_d\hsparen{z}=z$ and that for all $d\in\N$ it holds that
$\varphi_d\in C^1\hsparen{\R^{d+1},\R^{d+1}}$,
$\sup_{z\in\R^{d+1}}\hsabs{\varphi_d\hsparen{z}}\le2+2\mathfrak r$,
$\lipconstant\hsparen{\hsparen{\varphi_d}'}\le26/\hsparen{1+\mathfrak r}$, and
\begin{equation}\llabel{compression-bounds}
 \sup_{z\in\R^{d+1}}\operatornorm{\hsparen{\varphi_d}'\hsparen{z}}_{\op}
 \le\lipconstant\hsparen{\varphi_d}\le1\dott
\end{equation}}
\argument{
 \lref{local-bounds}; \lref{compression}; \lref{compression-bounds};
 the chain rule; the mean value theorem;
}{that for all $d\in\N$, $z\in\R^{d+1}$ it holds that
$F_d\circ\varphi_d\in C^1\hsparen{\R^{d+1},\R}$,
$\hsabs{\hsparen{F_d\circ\varphi_d}\hsparen{0}}=\hsabs{F_d\hsparen{0}}\le L_0$,
$\lipconstant\hsparen{F_d\circ\varphi_d}\le L_{2+2\mathfrak r}$, and
\begin{equation}\llabel{localized-gradient}
 \hsparen{\grad{\hsparen{F_d\circ\varphi_d}}}\hsparen{z}
 =\hsparen{\hsparen{\varphi_d}'\hsparen{z}}^{\mathsf T}
 \hsparen{\grad{F_d}}\hsparen{\varphi_d\hsparen{z}}\dott
\end{equation}}
\argument{
 \lref{local-bounds}; \lref{compression-bounds}; \lref{localized-gradient};
 the triangle inequality;
}{that for all $d\in\N$, $z,w\in\R^{d+1}$ it holds that
\begin{equation}\llabel{localized-modulus}
 \begin{split}
 &\hsabs{\hsparen{\grad{\hsparen{F_d\circ\varphi_d}}}\hsparen{z}
 -\hsparen{\grad{\hsparen{F_d\circ\varphi_d}}}\hsparen{w}}\\
 &\quad\le L_{2+2\mathfrak r}\operatornorm{\hsparen{\varphi_d}'\hsparen{z}-\hsparen{\varphi_d}'\hsparen{w}}_{\op}
 +K_{2+2\mathfrak r}\hsabs{\varphi_d\hsparen{z}-\varphi_d\hsparen{w}}
 \le\hsparen[\bigg]{\frac{26L_{2+2\mathfrak r}}{1+\mathfrak r}+K_{2+2\mathfrak r}}\hsabs{z-w}\dott
 \end{split}
\end{equation}}
\argument{
 the assumption that for all $d\in\N$, $t\in\hsopenclosed{0,T}$, $x\in\R^d$ it holds that
 $\hsabs{\hsparen{u_d\hsparen{t,x},\hsparen{\grad[x]{u_d}}\hsparen{t,x}}}\le\mathfrak r$;
 \lref{compression}; \lref{compression-bounds};
}{that for all $d\in\N$, $t\in\hsopenclosed{0,T}$, $x\in\R^d$ it holds that
\begin{equation}\llabel{localized-source}
 \hsparen{F_d\circ\varphi_d}\hsparen{u_d\hsparen{t,x},\hsparen{\grad[x]{u_d}}\hsparen{t,x}}
 =F_d\hsparen{u_d\hsparen{t,x},\hsparen{\grad[x]{u_d}}\hsparen{t,x}}\dott
\end{equation}}
\argument{
 \cref{def:analytic:mild-h.identity}; \lref{localized-source};
 the assumption that for all $d\in\N$ it holds that $u_d$ is a \mildsolution\ solution of $\hsparen{F_d,g_d}$;
}{that for all $d\in\N$ it holds that
$u_d$ is a \mildsolution\ solution of $\hsparen{F_d\circ\varphi_d,g_d}$ and that
for all $d\in\N$, $t\in\hsbrackets{0,T}$, $x\in\R^d$ it holds that
\begin{equation}\llabel{localized-solution}
 \textstyle u_d\hsparen{t,x}=\hsparen{\heatP_t\hsparen{g_d}}\hsparen{x}
 +\int_0^t\hsparen[\big]{\heatP_{t-s}\hsparen[\big]{\hsparen{F_d\circ\varphi_d}
 \hsparen{u_d\hsparen{s,\cdot},\hsparen{\grad[x]{u_d}}\hsparen{s,\cdot}}}}\hsparen{x}\dd s\dott
\end{equation}}
We claim that for all $d,m,N\in\N$,
$\mathcal H=\hsparen{\Omega,\mathfrak D_d,m,N,1,J,\iota}\in\programspace\hsparen{\Omega,\mathfrak D_d,1}$
there exists $\mathcal A\in\programspace\hsparen{\Omega,\mathcal D_d,1}$
with $\coord{\mathcal A}{3}=m+d+7$ and $\coord{\mathcal A}{6}=J$ such that for all
$y\in\R^m$, $\omega\in\Omega$, $\hsparen{\ell,p,V,\mu,t}\in\registerrun\hsparen{\mathcal H,y,\omega}$
there exists $\hsparen{n,q,W,\nu,s}\in\registerrun\hsparen{\mathcal A,y\mathbin{\tupleconcat}0_{\R^{d+7}},\omega}$
such that
$\operatorname{sel}_{m+d+7,1}\hsparen{W\hsparen{n},J}=\operatorname{sel}_{m,1}\hsparen{V\hsparen{\ell},J}$ and
\begin{equation}\llabel{transfer}
 \begin{split}
 \#\hsset{i\in\N_0\cap\hsclosedopen{0,n}\colon s\hsparen{i}\ne0}
 &\le\work\hsparen[\Big]{\mathop{\tupleconcat}\nolimits_{i=1}^n\hsparen{\nu\hsparen{i-1}}}\\
 &\le11\hsbrackets[\bigg]{\work\hsparen[\Big]{\mathop{\tupleconcat}\nolimits_{i=1}^\ell\hsparen{\mu\hsparen{i-1}}}
 +d{\textstyle\sum_{i=0}^{\ell-1}\mathbf1_{\hsset{\hsparen{1,4}}}\hsparen{t\hsparen{i}}}}\ifnocf.
 \end{split}
\end{equation}
\cfload[.]
In the following let $d,m,N\in\N$,
$\mathcal H=\hsparen{\Omega,\mathfrak D_d,m,N,1,J,\hsparen{\iota_1,\iota_2,\ldots,\iota_N}}
\in\programspace\hsparen{\Omega,\mathfrak D_d,1}$,
$M=m+d+7$, $P=\hsparen{3d+16}N$,
for every $j\in\hsset{1,2,\ldots,N}$ let $a_j=N+\hsparen{3d+15}\hsparen{j-1}$,
$b_j=a_j+2d+2$ and let $I_j\in\hsparen{\N\cap\hsbrackets{1,m}}^{d+1}$,
$H_j\in\hsparen{\N\cap\hsbrackets{1,m}}^1$, $\xi_j\in\N_0\cap\hsbrackets{0,N}$ satisfy
\begin{equation}\llabel{call-data}
 \hsparen{I_j,H_j,\xi_j}=
 \begin{cases}
 \hsparen{\coord{\iota_j}{3},\coord{\iota_j}{4},\coord{\iota_j}{5}}
 &\colon\hsparen{\coord{\iota_j}{1},\coord{\iota_j}{2}}=\hsparen{7,4}\\
 \hsparen{\mathop{\tupleconcat}\nolimits_{i=1}^{d+1}\hsparen{1},\hsparen{1},0}
 &\colon\hsparen{\coord{\iota_j}{1},\coord{\iota_j}{2}}\ne\hsparen{7,4},
 \end{cases}
\end{equation}
let $\kappa=\hsparen{\kappa_1,\kappa_2,\ldots,\kappa_P}
\in\hsparen{\coord{\registermodel\hsparen{\Omega,\mathcal D_d,M,P}}{1}}^P$
satisfy for all $j\in\hsset{1,2,\ldots,N}$, $i\in\hsset{1,2,\ldots,d+1}$ that
\begin{equation}\llabel{entry-code}
 \kappa_j=
 \begin{cases}
 \hsparen{0,m+1,0,a_j+1}&\colon\hsparen{\coord{\iota_j}{1},\coord{\iota_j}{2}}=\hsparen{7,4}\\
 \iota_j&\colon\hsparen{\coord{\iota_j}{1},\coord{\iota_j}{2}}\ne\hsparen{7,4},
 \end{cases}
\end{equation}
\begin{equation}\llabel{square-code}
 \kappa_{a_j+2i-1}=\hsparen{4,m+2,\coord{I_j}{i},\coord{I_j}{i},a_j+2i},\qquad
 \kappa_{a_j+2i}=\hsparen{2,m+1,m+1,m+2,a_j+2i+1},
\end{equation}
\begin{equation}\llabel{constant-code}
 \kappa_{b_j+1}=\hsparen{0,m+3,0,b_j+2},\qquad
 \kappa_{b_j+2}=\hsparen{0,m+4,\hsparen{1+\mathfrak r}^2,b_j+3},
\end{equation}
\begin{equation}\llabel{scale-code}
 \kappa_{b_j+3}=\hsparen{0,m+5,2\hsparen{1+\mathfrak r}^2,b_j+4},\qquad
 \kappa_{b_j+4}=\hsparen{0,m+6,1,b_j+5},
\end{equation}
\begin{equation}\llabel{test-code}
 \kappa_{b_j+5}=\hsparen{3,m+1,m+1,m+4,b_j+6},\qquad
 \kappa_{b_j+6}=\hsparen{6,m+1,m+3,b_j+7,b_j+8},
\end{equation}
\begin{equation}\llabel{positive-part-code}
 \kappa_{b_j+7}=\hsparen{1,m+1,m+3,b_j+9},\qquad
 \kappa_{b_j+8}=\hsparen{1,m+1,m+1,b_j+9},
\end{equation}
\begin{equation}\llabel{quotient-code}
 \kappa_{b_j+9}=\hsparen{5,m+1,m+1,m+5,b_j+10},\qquad
 \kappa_{b_j+10}=\hsparen{4,m+1,m+1,m+1,b_j+11},
\end{equation}
\begin{equation}\llabel{denominator-code}
 \kappa_{b_j+11}=\hsparen{2,m+1,m+1,m+6,b_j+12},\qquad
 \kappa_{b_j+11+i}=\hsparen{5,m+6+i,\coord{I_j}{i},m+1,b_j+12+i},
\end{equation}
\begin{equation}\llabel{query-code}
 \text{and}\qquad
 \kappa_{b_j+d+13}=\hsparen{7,4,\hsparen{m+7,m+8,\ldots,M},H_j,\xi_j},
\end{equation}
and let $\mathcal A=\hsparen{\Omega,\mathcal D_d,M,P,1,J,\kappa}$ \cfload.
\startnewargseq
\argument{
 \cref{def:cost:register.register-selection}; \cref{def:cost:register.register-replacement};
 \cref{def:cost:register.register-arithmetic}; \cref{def:cost:register.register-instructions};
 \cref{def:cost:register.register-transition};
 \lref{oracles}; \lref{compression}; the fact that for all $d\in\N$, $z\in\R^{d+1}$ it holds that
 $\Phi_d\hsparen{\cdot,z}=\phi_{\hsparen{d,4}}\hsparen{\cdot,\varphi_d\hsparen{z}}$; \lref{call-data}; \lref{entry-code};
 \lref{square-code}; \lref{constant-code}; \lref{scale-code}; \lref{test-code}; \lref{positive-part-code};
 \lref{quotient-code}; \lref{denominator-code}; \lref{query-code};
}{that for all $j\in\hsset{1,2,\ldots,N}$, $y\in\R^m$, $x\in\R^{d+7}$, $\omega\in\Omega$,
$z\in\R^{d+1}$ with $\hsparen{\coord{\iota_j}{1},\coord{\iota_j}{2}}=\hsparen{7,4}$ and
$z=\operatorname{sel}_{m,d+1}\hsparen{y,I_j}$ there exist
$p\colon\hsset{0,1,\ldots,3d+15}\to\hsset{0,1,\ldots,P}$,
$V\colon\hsset{0,1,\ldots,3d+15}\to\R^M$,
$\mu\colon\hsset{0,1,\ldots,3d+14}\to\hsset{0,1}$, and
$t\colon\hsset{0,1,\ldots,3d+14}\to\hsset{0,\hsparen{1,4}}$
with $p\hsparen{0}=j$, $V\hsparen{0}=y\mathbin{\tupleconcat}x$, and
$\min_{i\in\hsset{0,1,\ldots,3d+14}}p\hsparen{i}\ge1$
such that for all $i\in\hsset{0,1,\ldots,3d+14}$, $k\in\hsset{1,2,\ldots,d+1}$ it holds that
\begin{equation}\llabel{call-path}
 \hsparen{\hsparen{\kappa_{p\hsparen{i}},\omega,V\hsparen{i}},
 \hsparen{p\hsparen{i+1},V\hsparen{i+1},\mu\hsparen{i},t\hsparen{i}}}
 \in\coord{\registermodel\hsparen{\Omega,\mathcal D_d,M,P}}{2},
\end{equation}
\begin{equation}\llabel{call-accumulator}
 \coord{V\hsparen{2k+1}}{m+1}={\textstyle\sum_{l=1}^k\hsparen{\coord{z}{l}}^2},\qquad
 \coord{V\hsparen{2d+11}}{m+1}=v_d\hsparen{z},
\end{equation}
\begin{equation}\llabel{call-argument}
 \coord{V\hsparen{2d+13}}{m+1}=1+\hsparen{v_d\hsparen{z}}^2,\qquad
 \coord{V\hsparen{3d+14}}{m+6+k}=\coord{\varphi_d\hsparen{z}}{k},
\end{equation}
\begin{equation}\llabel{call-value}
 \operatorname{sel}_{M,m}\hsparen{V\hsparen{3d+15},\hsparen{1,2,\ldots,m}}
 =\operatorname{rep}_{m,1}\hsparen{y,H_j,\hsparen{\Phi_d\hsparen{\omega,z}}},
\end{equation}
\begin{equation}\llabel{call-charge}
 p\hsparen{3d+15}=\xi_j,\qquad
 t\hsparen{3d+14}=\hsparen{1,4},\qquad\text{and}\qquad
 {\textstyle\sum_{l=0}^{3d+14}\mu\hsparen{l}}=3d+9\dott
\end{equation}}
In the following for every $\ell\in\N$ and every $t\colon\N_0\cap\hsclosedopen{0,\ell}\to
\hsset{0}\cup\hsparen{\hsset{1}\times\hsset{1,2,3,4}}$ let
$\rho_{\ell,t}\colon\hsset{0,1,\ldots,\ell}\to\N_0$ satisfy for all $i\in\hsset{0,1,\ldots,\ell}$ that
\begin{equation}\llabel{entry-times}
 \rho_{\ell,t}\hsparen{i}=i+\hsparen{3d+14}{\textstyle\sum_{j=1}^i
 \mathbf1_{\hsset{\hsparen{1,4}}}\hsparen{t\hsparen{j-1}}}\ifnocf.
\end{equation}
\cfload[.]
\startnewargseq
\argument{
 \cref{def:cost:register.register-transition}; \cref{def:cost:register.register-input-runs};
 the fact that for all $d\in\N$, $z\in\R^{d+1}$ it holds that
 $\Phi_d\hsparen{\cdot,z}=\phi_{\hsparen{d,4}}\hsparen{\cdot,\varphi_d\hsparen{z}}$; \lref{call-data}; \lref{entry-code};
 \lref{call-path}; \lref{call-value}; \lref{call-charge}; \lref{entry-times};
 the fact that for all $j\in\hsset{1,2,\ldots,N}$ with
 $\hsparen{\coord{\iota_j}{1},\coord{\iota_j}{2}}\ne\hsparen{7,4}$ it holds that $\kappa_j=\iota_j$;
}{that for all $y\in\R^m$, $\omega\in\Omega$,
$\hsparen{\ell,p,V,\mu,t}\in\registerrun\hsparen{\mathcal H,y,\omega}$ there exists
$\hsparen{n,q,W,\nu,s}\in\registerrun\hsparen{\mathcal A,y\mathbin{\tupleconcat}0_{\R^{d+7}},\omega}$
with $n=\rho_{\ell,t}\hsparen{\ell}$ such that for all $i\in\hsset{0,1,\ldots,\ell}$,
$k\in\hsset{1,2,\ldots,\ell}$ it holds that
\begin{equation}\llabel{matching-states}
 q\hsparen{\rho_{\ell,t}\hsparen{i}}=p\hsparen{i},\qquad
 \operatorname{sel}_{M,m}\hsparen{W\hsparen{\rho_{\ell,t}\hsparen{i}},\hsparen{1,2,\ldots,m}}=V\hsparen{i},
\end{equation}
\begin{equation}\llabel{matching-charges}
 \text{and}\qquad
 {\textstyle\sum_{j=\rho_{\ell,t}\hsparen{k-1}}^{\rho_{\ell,t}\hsparen{k}-1}\nu\hsparen{j}}
 =\mu\hsparen{k-1}+\hsparen{3d+8}\mathbf1_{\hsset{\hsparen{1,4}}}\hsparen{t\hsparen{k-1}}\dott
\end{equation}}
\argument{
 \cref{def:cost:register.register-instructions}; \cref{def:cost:register.register-transition};
 \cref{def:cost:register.register-programs}; \cref{def:cost:register.register-runs};
 \cref{def:cost:register.register-input-runs};
 \lref{matching-states}; \lref{matching-charges};
 the fact that for all $\omega\in\Omega$ it holds that
 $\#\registerrun\hsparen{\mathcal H,0_{\R^m},\omega}=1$ and
 $\#\registerrun\hsparen{\mathcal A,0_{\R^M},\omega}\le1$;
}{that
\begin{equation}\llabel{admissible-program}
 \mathcal A\in\programspace\hsparen{\Omega,\mathcal D_d,1}\dott
\end{equation}}
\argument{
 \cref{def:cost:register.register-transition}; \cref{def:cost:register.register-input-runs};
 \cref{set:cost:work.work-trace};
 \lref{oracles}; \lref{entry-times}; \lref{matching-states}; \lref{matching-charges}; \lref{admissible-program};
 the fact that for all $y\in\R^M$, $\omega\in\Omega$,
 $\hsparen{n,q,W,\nu,s}\in\registerrun\hsparen{\mathcal A,y,\omega}$, $i\in\N_0\cap\hsclosedopen{0,n}$
 it holds that $1-\mathbf1_{\hsset{0}}\hsparen{s\hsparen{i}}\le\nu\hsparen{i}$;
 the fact that $3d+8\le11d$;
 the fact that $d,m,N\in\N$ and
 $\mathcal H=\hsparen{\Omega,\mathfrak D_d,m,N,1,J,\iota}\in\programspace\hsparen{\Omega,\mathfrak D_d,1}$
 were arbitrary;
}{\lref{transfer}\dott}

\startnewargseq
\argument{
 the assumption that for all $d\in\N$, $x,y\in\R^d$ it holds that
 $\hsabs{g_d\hsparen{x}}\le G_0$ and $\hsabs{g_d\hsparen{x}-g_d\hsparen{y}}\le G_1\hsabs{x-y}$;
 \lref{oracles}; the fact that for all $d\in\N$, $z\in\R^{d+1}$ it holds that
 $\Phi_d\hsparen{\cdot,z}=\phi_{\hsparen{d,4}}\hsparen{\cdot,\varphi_d\hsparen{z}}$;
 \lref{localized-gradient}; \lref{localized-modulus}; \lref{localized-solution}; \lref{transfer};
 the fact that for all $d\in\N$ it holds that
 $\supnorm{g_d}_\infty\le G_0$ and $\lipconstant\hsparen{g_d}\le G_1$;
 the fact that for all $d\in\N$ it holds that
 $u_d$ is a \mildsolution\ solution of $\hsparen{F_d\circ\varphi_d,g_d}$;
 the fact that for all $d,m\in\N$, $x\in\R^d$ with $m\ge d$ it holds that
 $\hsparen{x\mathbin{\tupleconcat}\mathop{\tupleconcat}\nolimits_{j=1}^{m-d}\hsparen{0}}
 \mathbin{\tupleconcat}0_{\R^{d+7}}=x\mathbin{\tupleconcat}\mathop{\tupleconcat}\nolimits_{j=1}^{m+7}\hsparen{0}$;
 \cref{cor:cost:sharp.finite,cor:cost:sharp.error,cor:cost:sharp.evaluation} in \cref{cor:cost:sharp}
 (applied for every $\theta\in\hsparen{0,1}$, $\eta\in\hsparen{0,\infty}$ with
 $T\curvearrowleft T$, $\eta\curvearrowleft\eta$, $\theta\curvearrowleft\theta$,
 $L_0\curvearrowleft L_0$, $L_1\curvearrowleft L_{2+2\mathfrak r}$, $G_0\curvearrowleft G_0$, $G_1\curvearrowleft G_1$,
 $\hsparen{K_R}_{R\in\R}\curvearrowleft\hsparen{26L_{2+2\mathfrak r}/\hsparen{1+\mathfrak r}+K_{2+2\mathfrak r}}_{R\in\R}$,
 $\hsparen{g_d}_{d\in\N}\curvearrowleft\hsparen{g_d}_{d\in\N}$,
 $\hsparen{F_d}_{d\in\N}\curvearrowleft\hsparen{F_d\circ\varphi_d}_{d\in\N}$,
 $\hsparen{u_d}_{d\in\N}\curvearrowleft\hsparen{u_d}_{d\in\N}$,
 $\hsparen{\Omega,\mathcal S,\Prob}\curvearrowleft\hsparen{\Omega,\mathcal S,\Prob}$,
 $\hsparen{D_{\hsparen{d,i}},\phi_{\hsparen{d,i}},\varphi_{\hsparen{d,i}}}_{d\in\N,\,i\in\hsset{1,2,3,4}}
 \allowbreak\curvearrowleft\allowbreak
 \hsparen{D_{\hsparen{d,i}},\coord{\coord{\mathfrak D_d}{i}}{4},\psi_{\hsparen{d,i}}}_{d\in\N,\,i\in\hsset{1,2,3,4}}$,
 $\hsparen{\mathcal D_d}_{d\in\N}\curvearrowleft\hsparen{\mathfrak D_d}_{d\in\N}$
 in the notation of \cref{cor:cost:sharp});
 the fact that for all $d\in\N$, $\alpha,\beta,c\in\hsclosedopen{0,\infty}$, $\varepsilon\in\hsopenclosed{0,1}$, $p\in\R$
 with $\alpha+d\beta\le c\hsparen{d+1}^2\varepsilon^{-p}$ it holds that
 $11\hsparen{\alpha+d\beta}\le\hsparen{11c}\hsparen{d+1}^2\varepsilon^{-p}$;
}{\cref{cor:cost:local.finite,cor:cost:local.error,cor:cost:local.evaluation}\dott}
\end{aproof}

\begin{athm}{theorem}{thm:cost:dissipative}
Assume \cref{set:cost:work}, let $T\in\hsparen{0,\infty}$,
$G_0,G_1,\ell\in\hsclosedopen{0,\infty}$, $\rho\in\hsclosedopen{G_0,\infty}$,
for every $R\in\R$ let $L_R,K_R\in\R$,
for every $d\in\N$ let $g_d\in C\hsparen{\R^d,\R}$ satisfy for all $x,y\in\R^d$ that
$\hsabs{g_d\hsparen{x}}\le G_0$ and
$\hsabs{g_d\hsparen{x}-g_d\hsparen{y}}\le G_1\hsabs{x-y}$
and let $F_d=\hsparen{F_d\hsparen{y,p}}_{\hsparen{y,p}\in\R\times\R^d}\in C^1\hsparen{\R\times\R^d,\R}$
satisfy for all $R\in\hsclosedopen{1,\infty}$, $z,w\in\R^{d+1}$ with
$\max\hsset{\hsabs{z},\hsabs{w}}\le R$ that
\begin{equation}\llabel{eq:cost:dissipative-local}
 \hsabs{F_d\hsparen{0,0}}\le L_0,\qquad
 \hsabs{\hsparen{\grad{F_d}}\hsparen{z}}\le L_R,\qquad\text{and}\qquad
 \hsabs{\hsparen{\grad{F_d}}\hsparen{z}-\hsparen{\grad{F_d}}\hsparen{w}}\le K_R\hsabs{z-w},
\end{equation}
assume for all $d\in\N$, $y\in\hsbrackets{-\rho,\rho}$, $p\in\R^d$ that
\begin{equation}\llabel{eq:cost:dissipative-signs}
 F_d\hsparen{\rho,0}\le0\le F_d\hsparen{-\rho,0}
 \qquad\text{and}\qquad
 \hsparen{\partial_y F_d}\hsparen{y,p}\le\ell,
\end{equation}
let $\Omega=\hsparen{\R\times\hsbrackets{0,1}}^\N$, $\mathcal S=\mathcal B\hsparen{\Omega}$,
$\Prob=\hsparen{\mathcal N\hsparen{0,1}\otimes\operatorname{Unif}\hsparen{\hsbrackets{0,1}}}^{\otimes\N}$,
for every $d\in\N$ let $D_{\hsparen{d,1}}=\N$, $D_{\hsparen{d,2}}=\N$,
$D_{\hsparen{d,3}}=\R^d$, $D_{\hsparen{d,4}}=\R^{d+1}$,
for every $d\in\N$, $i\in\hsset{1,2,3,4}$ let
$\phi_{\hsparen{d,i}}\colon\Omega\times D_{\hsparen{d,i}}\to\R$ and
$\psi_{\hsparen{d,i}}\colon\Omega\times D_{\hsparen{d,i}}\to\hsset{1}$ be functions,
assume for all $d,m\in\N$, $\omega=\hsparen{\omega_1,\omega_2,\ldots}\in\Omega$,
$x\in\R^d$, $z\in\R^{d+1}$ that
$\hsparen{\phi_{\hsparen{d,1}}\hsparen{\omega,m},\phi_{\hsparen{d,2}}\hsparen{\omega,m},
\phi_{\hsparen{d,3}}\hsparen{\omega,x},\phi_{\hsparen{d,4}}\hsparen{\omega,z}}
=\coord{\omega}{m}\mathbin{\tupleconcat}\hsparen{g_d\hsparen{x},F_d\hsparen{z}}$,
and for every $d\in\N$ let
\begin{equation}\llabel{oracle-dictionary}
 \mathcal D_d=\hsparen[\Bigg]{\begin{aligned}
 &\hsparen{1,1,D_{\hsparen{d,1}},\phi_{\hsparen{d,1}},\psi_{\hsparen{d,1}}},
 \hsparen{1,1,D_{\hsparen{d,2}},\phi_{\hsparen{d,2}},\psi_{\hsparen{d,2}}},\\
 &\hsparen{d,1,D_{\hsparen{d,3}},\phi_{\hsparen{d,3}},\psi_{\hsparen{d,3}}},
 \hsparen{d+1,1,D_{\hsparen{d,4}},\phi_{\hsparen{d,4}},\psi_{\hsparen{d,4}}}
 \end{aligned}}\ifnocf.
\end{equation}
\cfload[.]
Then there exist $u_d=\hsparen{u_d\hsparen{t,x}}_{\hsparen{t,x}\in\hsbrackets{0,T}\times\R^d}
\in C\hsparen{\hsbrackets{0,T}\times\R^d,\R}$, $d\in\N$, such that
\begin{enumerate}[label=(\roman*),noitemsep]
\item\llabel{existence} it holds for all $d\in\N$ that
$u_d$ is a \mildsolution\ solution of $\hsparen{F_d,g_d}$,
\item\llabel{regularity} it holds for all $d\in\N$, $t\in\hsopenclosed{0,T}$, $x\in\R^d$ that
$u_d\vert_{\hsopenclosed{0,T}\times\R^d}\in C^{1,2}\hsparen{\hsopenclosed{0,T}\times\R^d,\R}$,
$\hsabs{\hsparen{\grad[x]{u_d}}\hsparen{t,x}}\le e^{\ell t}G_1$,
$u_d\hsparen{0,x}=g_d\hsparen{x}$, and
\begin{equation}\llabel{eq:cost:dissipative-pde}
 \hsparen{\partial_t u_d}\hsparen{t,x}
 =\hsparen{\Delta_x u_d}\hsparen{t,x}
 +F_d\hsparen{u_d\hsparen{t,x},\hsparen{\grad[x]{u_d}}\hsparen{t,x}},
\end{equation}
\item\llabel{uniqueness} it holds for all $d\in\N$, $v\in C\hsparen{\hsbrackets{0,T}\times\R^d,\R}$
with the property that $v$ is a \mildsolution\ solution of $\hsparen{F_d,g_d}$ that $v=u_d$,
\item\llabel{bounds} it holds for all $d\in\N$, $t\in\hsbrackets{0,T}$ that
$\supnorm{u_d\hsparen{t,\cdot}}_\infty\le \rho$ and
$\lipconstant\hsparen{u_d\hsparen{t,\cdot}}\le e^{\ell t}G_1$, and
\item\llabel{approximation} for all $\eta\in\hsparen{0,\infty}$ there exists $c\in\hsparen{0,\infty}$ such that
for all $d\in\N$, $\varepsilon\in\hsopenclosed{0,1}$ there exist a measurable
$\mathcal U_{d,\varepsilon}\colon\R^d\times\Omega\to\R$ and
$\mathcal T_{d,\varepsilon}\in\programspace\hsparen{\Omega,\mathcal D_d,1}$
with $\coord{\mathcal T_{d,\varepsilon}}{3}\ge d$ such that
\begin{enumerate}[label=(\alph*),noitemsep]
\item\llabel{finite} it holds that $\mathcal U_{d,\varepsilon}$ has a \finiteseed,
\item\llabel{accuracy} it holds that
$\sup_{x\in\R^d}\LpNorm{\mathcal U_{d,\varepsilon}\hsparen{x}-u_d\hsparen{T,x}}_{L^2\hsparen{\Prob;\R}}\le\varepsilon$, and
\item\llabel{evaluation} for all $x\in\R^d$, $\omega\in\Omega$ there exists
$\hsparen{r,q,V,\mu,t}\in\registerrun\hsparen{\mathcal T_{d,\varepsilon},
 x\mathbin{\tupleconcat}\mathop{\tupleconcat}\nolimits_{j=1}^{\coord{\mathcal T_{d,\varepsilon}}{3}-d}\hsparen{0},\omega}$
such that
$\operatorname{sel}_{\coord{\mathcal T_{d,\varepsilon}}{3},1}\hsparen{V\hsparen{r},\coord{\mathcal T_{d,\varepsilon}}{6}}
=\hsparen{\mathcal U_{d,\varepsilon}\hsparen{x,\omega}}$ and
\begin{equation}\llabel{eq:cost:dissipative-result}
 \#\hsset{j\in\N_0\cap\hsclosedopen{0,r}\colon t\hsparen{j}\ne0}
 \le\work\hsparen[\Big]{\mathop{\tupleconcat}\nolimits_{j=1}^r\hsparen{\mu\hsparen{j-1}}}
 \le cd^2\varepsilon^{-\hsparen{6+\eta}}.
\end{equation}
\end{enumerate}
\end{enumerate}
\cfout
\end{athm}
\begin{aproof}
\csname @cref@compressfalse\endcsname
Throughout this proof for every $d\in\N$, $a\in\hsclosedopen{0,\infty}$ let
$Q_{d,a}\colon\R\times\R^d\to\R\times\R^d$ satisfy for all $y\in\R$, $p\in\R^d$ that
\begin{equation}\llabel{projection}
 Q_{d,a}\hsparen{y,p}=\hsparen[\Bigg]{\clip_{-\rho-a,\rho+a}\hsparen{y},
 \frac{\hsparen{1+a+e^{\ell T}G_1}p}{\max\hsset{1+a+e^{\ell T}G_1,\hsabs{p}}}}
\end{equation}
and for every $d\in\N$ let $f_d=F_d\circ Q_{d,0}$, $\lambda_d=2d+1+L_{1+\rho+e^{\ell T}G_1}$ \cfload.
\startnewargseq
\argument{
 \lref{eq:cost:dissipative-local}; \lref{projection};
 the fact that for all $d\in\N$, $a\in\hsclosedopen{0,\infty}$, $z\in\R^{d+1}$,
 $y\in\hsbrackets{-\rho-a,\rho+a}$, $p\in\R^d$ with $\hsabs{p}\le1+a+e^{\ell T}G_1$ it holds that
 $\hsinner{z-Q_{d,a}\hsparen{z},\hsparen{y,p}-Q_{d,a}\hsparen{z}}\le0$;
 the projection theorem for closed convex sets; the mean value theorem;
}{that for all $d\in\N$, $a\in\hsclosedopen{0,\infty}$ it holds that
$\supnorm{Q_{d,a}}_\infty\le1+\rho+2a+e^{\ell T}G_1$, $\lipconstant\hsparen{Q_{d,a}}\le1$,
$\hsabs{\hsparen{F_d\circ Q_{d,a}}\hsparen{0,0}}=\hsabs{F_d\hsparen{0,0}}\le L_0$, and
\begin{equation}\llabel{projection-bounds}
 \lipconstant\hsparen{F_d\circ Q_{d,a}}\le L_{1+\rho+2a+e^{\ell T}G_1}\dott
\end{equation}}
\argument{
 \lref{eq:cost:dissipative-signs}; \lref{projection}; \lref{projection-bounds};
 the fact that for all $y,z\in\R$ with $y\ge z$ it holds that
 $0\le\clip_{-\rho,\rho}\hsparen{y}-\clip_{-\rho,\rho}\hsparen{z}\le y-z$;
 the assumption that $\ell\ge0$; the mean value theorem;
}{that for all $d\in\N$, $\delta\in\hsset{-1,1}$, $y,z\in\R$, $p,q\in\R^d$ with $y\ge z$ it holds that
$\delta f_d\hsparen{\delta \rho,0}=\delta F_d\hsparen{\delta \rho,0}\le0$ and
\begin{equation}\llabel{one-sided-bound}
 f_d\hsparen{y,p}-f_d\hsparen{z,q}
 \le\ell\hsparen{y-z}+f_d\hsparen{z,p}-f_d\hsparen{z,q}
 \le\ell\hsparen{y-z}+L_{1+\rho+e^{\ell T}G_1}\hsabs{p-q}\dott
\end{equation}}
\argument{
 the assumption that for all $d\in\N$, $x,y\in\R^d$ it holds that
 $\hsabs{g_d\hsparen{x}}\le G_0$ and $\hsabs{g_d\hsparen{x}-g_d\hsparen{y}}\le G_1\hsabs{x-y}$;
 \lref{projection-bounds};
 the fact that for all $d\in\N$, $t\in\hsbrackets{0,T}$, $x\in\R^d$, $z\in\R^{d+1}$ it holds that
 $\spacetimeextension{f_d}\hsparen{t,x,z}=f_d\hsparen{z}$ and
 $\lipconstant\hsparen{\spacetimeextension{f_d}\hsparen{t,\cdot,z}}=0$;
 \cref{prop:analytic:solution-h.solution,prop:analytic:solution-h.regularity}
 in \cref{prop:analytic:solution-h} (applied for every $d\in\N$ with
 $d\curvearrowleft d$, $T\curvearrowleft T$, $L_1\curvearrowleft L_0$, $L_2\curvearrowleft L_{1+\rho+e^{\ell T}G_1}$,
 $L_3\curvearrowleft0$, $L_4\curvearrowleft G_0$, $L_5\curvearrowleft G_1$,
 $F\curvearrowleft f_d$, $g\curvearrowleft g_d$ in the notation of \cref{prop:analytic:solution-h});
}{that there exist $u_d=\hsparen{u_d\hsparen{t,x}}_{\hsparen{t,x}\in\hsbrackets{0,T}\times\R^d}
\in C\hsparen{\hsbrackets{0,T}\times\R^d,\R}$, $d\in\N$, which satisfy that
for all $d\in\N$ it holds that $u_d$ is a \mildsolution\ solution of $\hsparen{f_d,g_d}$ and that
\begin{equation}\llabel{projected-solutions}
 u_d\vert_{\hsopenclosed{0,T}\times\R^d}\in C^{1,2}\hsparen{\hsopenclosed{0,T}\times\R^d,\R}\dott
\end{equation}}
In the following for every $d\in\N$ let $k_d\colon\hsopenclosed{0,T}\times\R^d\to\R$
satisfy for all $t\in\hsopenclosed{0,T}$, $x\in\R^d$ that
$k_d\hsparen{t,x}=f_d\hsparen{u_d\hsparen{t,x},\hsparen{\grad[x]{u_d}}\hsparen{t,x}}$ \cfload.
\startnewargseq
\argument{
 \cref{def:analytic:heat-h.kernel}; \cref{def:analytic:mild-h.identity};
 the assumption that for all $d\in\N$, $x,y\in\R^d$ it holds that
 $\hsabs{g_d\hsparen{x}}\le G_0$ and $\hsabs{g_d\hsparen{x}-g_d\hsparen{y}}\le G_1\hsabs{x-y}$;
 \lref{eq:cost:dissipative-local}; \lref{projection}; \lref{projection-bounds}; \lref{projected-solutions};
 the fact that for all $d\in\N$, $r,s\in\hsparen{0,\infty}$, $v\in C\hsparen{\R^d,\R}$
 with $\supnorm{v}_\infty<\infty$ it holds that $\heatP_r\hsparen{\heatP_s\hsparen{v}}=\heatP_{r+s}\hsparen{v}$;
 Fubini's theorem;
}{that for all $d\in\N$, $t\in\hsopenclosed{0,T}$, $h\in\hsparen{0,t}$, $x\in\R^d$ it holds that
$k_d\in C\hsparen{\hsopenclosed{0,T}\times\R^d,\R}$,
$\supnorm{k_d}_\infty\le L_0+L_{1+\rho+e^{\ell T}G_1}\hsparen{1+\rho+e^{\ell T}G_1}$, $u_d\hsparen{0,x}=g_d\hsparen{x}$, and
\begin{equation}\llabel{restart}
 u_d\hsparen{t,x}=\hsparen{\heatP_h\hsparen{u_d\hsparen{t-h,\cdot}}}\hsparen{x}
 +\int_{t-h}^t\hsparen{\heatP_{t-s}\hsparen{k_d\hsparen{s,\cdot}}}\hsparen{x}\dd s\dott
\end{equation}}
\argument{
 \lref{projected-solutions};
 the fact that for all $d\in\N$ it holds that $\supnorm{u_d}_\infty<\infty$;
 the extreme value theorem; Taylor's theorem;
}{that for all $d\in\N$, $t\in\hsopenclosed{0,T}$, $x\in\R^d$, $z=\hsparen{z_1,\ldots,z_d}\in\R^d$ it holds that
\begin{equation}\llabel{difference-bound}
 \sup_{h\in\hsparen[\big]{0,\frac{t}{2}},\,y\in\R^d}
 \frac{\hsabs{2u_d\hsparen{t,x}-u_d\hsparen{t-h,x+y}-u_d\hsparen{t-h,x-y}}}{h+\hsabs{y}^2}<\infty
\end{equation}
and
\begin{equation}\llabel{difference-limit}
 \begin{aligned}
 &\lim_{h\to0}
 \frac{2u_d\hsparen{t,x}-\sum_{\delta\in\hsset{-1,1}}u_d\hsparen{t-h,x+\delta\sqrt{2h}\,z}}{2h}\\
 &\qquad=\hsparen{\partial_t u_d}\hsparen{t,x}
 -{\textstyle\sum_{i,j=1}^d \coord{z}{i}\coord{z}{j}\hsparen{\partial_{x_i}\partial_{x_j}u_d}\hsparen{t,x}}\dott
 \end{aligned}
\end{equation}}
\argument{
 \cref{def:analytic:heat-h.kernel}; \lref{restart}; \lref{difference-bound}; \lref{difference-limit};
 the fact that for all $d\in\N$, $i,j\in\N\cap\hsbrackets{1,d}$ it holds that
 $\int_{\R^d}\coord{z}{i}\coord{z}{j}\allowbreak\hsparen{2\pi}^{-d/2}e^{-\hsabs{z}^2/2}\dd z=\mathbf1_{\hsset{i}}\hsparen{j}$;
 the change of variables formula; the dominated convergence theorem;
}{that for all $d\in\N$, $t\in\hsopenclosed{0,T}$, $x\in\R^d$ it holds that
\begin{equation}\llabel{projected-equation}
 \begin{aligned}
 &\hsparen{\partial_t u_d}\hsparen{t,x}-\hsparen{\Delta_x u_d}\hsparen{t,x}
 =\lim_{h\to0}\frac{u_d\hsparen{t,x}-\hsparen{\heatP_h\hsparen{u_d\hsparen{t-h,\cdot}}}\hsparen{x}}{h}\\
 &\qquad=\lim_{h\to0}\int_0^1\hsparen{\heatP_{hr}\hsparen{k_d\hsparen{t-hr,\cdot}}}\hsparen{x}\dd r
 =k_d\hsparen{t,x}\dott
 \end{aligned}
\end{equation}}
In the following for every $d\in\N$, $i\in\hsset{-1,0,1}$, $h\in\R^d$ let
$w_{d,i,h}=\hsparen{w_{d,i,h}\hsparen{t,x}}_{\hsparen{t,x}\in\hsbrackets{0,T}\times\R^d}
\colon\hsbrackets{0,T}\times\R^d\to\R$ satisfy for all $t\in\hsbrackets{0,T}$, $x\in\R^d$ that
\begin{equation}\llabel{comparison-functions}
 w_{d,i,h}\hsparen{t,x}=
 \begin{cases}
 e^{-\hsparen{\lambda_d+\ell}t}\hsparen{iu_d\hsparen{t,x}-\rho}&\colon i\in\hsset{-1,1}\\
 e^{-\hsparen{\lambda_d+\ell}t}\hsparen{u_d\hsparen{t,x+h}-u_d\hsparen{t,x}-e^{\ell t}G_1\hsabs{h}}&\colon i=0\ifnocf.
 \end{cases}
\end{equation}
\cfload[.]
\startnewargseq
\argument{
 the assumption that for all $d\in\N$, $x,y\in\R^d$ it holds that
 $\hsabs{g_d\hsparen{x}}\le G_0$ and $\hsabs{g_d\hsparen{x}-g_d\hsparen{y}}\le G_1\hsabs{x-y}$;
 \lref{projected-solutions}; \lref{restart}; \lref{comparison-functions};
 the assumption that $\rho\ge G_0$;
}{that for all $d\in\N$, $i\in\hsset{-1,0,1}$, $h,x\in\R^d$ it holds that
$w_{d,i,h}\in C\hsparen{\hsbrackets{0,T}\times\R^d,\R}$,
$w_{d,i,h}\vert_{\hsopenclosed{0,T}\times\R^d}\in C^{1,2}\hsparen{\hsopenclosed{0,T}\times\R^d,\R}$,
$\supnorm{w_{d,i,h}}_\infty<\infty$, and
\begin{equation}\llabel{comparison-boundary}
 w_{d,i,h}\hsparen{0,x}\le0\dott
\end{equation}}
\argument{
 \lref{one-sided-bound}; \lref{restart}; \lref{projected-equation}; \lref{comparison-functions}; \lref{comparison-boundary};
 the assumption that $\ell\ge0$;
 the assumption that $G_1\ge0$; the product rule;
}{that for all $d\in\N$, $i\in\hsset{-1,0,1}$, $h,x\in\R^d$, $t\in\hsopenclosed{0,T}$
with $w_{d,i,h}\hsparen{t,x}>0$ it holds that
\begin{equation}\llabel{comparison-inequality}
 \begin{aligned}
 &e^{\hsparen{\lambda_d+\ell}t}\hsbrackets[\big]{\hsparen{\partial_t w_{d,i,h}}\hsparen{t,x}
 -\hsparen{\Delta_x w_{d,i,h}}\hsparen{t,x}+\lambda_d w_{d,i,h}\hsparen{t,x}}\\
 &\quad=\begin{cases}
 i k_d\hsparen{t,x}-\ell\hsparen{i u_d\hsparen{t,x}-\rho}&\colon i\in\hsset{-1,1}\\
 k_d\hsparen{t,x+h}-k_d\hsparen{t,x}-\ell\hsparen{u_d\hsparen{t,x+h}-u_d\hsparen{t,x}}&\colon i=0
 \end{cases}\\
 &\quad\le L_{1+\rho+e^{\ell T}G_1}e^{\hsparen{\lambda_d+\ell}t}\hsabs{\hsparen{\grad[x]{w_{d,i,h}}}\hsparen{t,x}}\dott
 \end{aligned}
\end{equation}}
\argument{
 \lref{comparison-boundary};
 the fact that for all $d\in\N$, $i\in\hsset{-1,0,1}$, $h\in\R^d$, $R\in\hsparen{0,\infty}$ it holds that
 $\sup_{r\in\hsbrackets{0,T},\,z\in\R^d,\,\hsabs{z}\ge R}
 \hsbrackets{1+\hsabs{z}^2}^{-1}\hsabs{w_{d,i,h}\hsparen{r,z}}
 \le\hsbrackets{1+R^2}^{-1}\supnorm{w_{d,i,h}}_\infty$;
 the extreme value theorem;
}{that for all $d\in\N$, $i\in\hsset{-1,0,1}$, $h\in\R^d$ with
$\sup_{t\in\hsbrackets{0,T},\,x\in\R^d}w_{d,i,h}\hsparen{t,x}>0$
there exist $s\in\hsopenclosed{0,T}$, $y\in\R^d$ such that
\begin{equation}\llabel{comparison-maximum}
 0<\frac{w_{d,i,h}\hsparen{s,y}}{1+\hsabs{y}^2}
 =\sup_{t\in\hsbrackets{0,T},\,x\in\R^d}\frac{w_{d,i,h}\hsparen{t,x}}{1+\hsabs{x}^2}\dott
\end{equation}}
\argument{
 \lref{comparison-boundary}; \lref{comparison-maximum};
 the fact that for all $s\in\hsopenclosed{0,T}$, $r\in\hsparen{0,s}$, $\chi\in C^1\hsparen{\hsbrackets{r,s},\R}$
 with $\chi\hsparen{s}=\max_{t\in\hsbrackets{r,s}}\chi\hsparen{t}$ it holds that $\chi'\hsparen{s}\ge0$;
 the product rule; 
}{that for all $d\in\N$, $i\in\hsset{-1,0,1}$, $h\in\R^d$ with
$\sup_{t\in\hsbrackets{0,T},\,x\in\R^d}w_{d,i,h}\hsparen{t,x}>0$
there exist $s\in\hsopenclosed{0,T}$, $y\in\R^d$ with $w_{d,i,h}\hsparen{s,y}>0$ such that
\begin{equation}\llabel{comparison-contact}
 \textstyle \hsparen{\partial_t w_{d,i,h}}\hsparen{s,y}\ge0,\quad
 \hsparen{\grad[x]{w_{d,i,h}}}\hsparen{s,y}=\frac{2y\,w_{d,i,h}\hsparen{s,y}}{1+\hsabs{y}^2},\quad
 \text{and}\quad
 \hsparen{\Delta_x w_{d,i,h}}\hsparen{s,y}\le\frac{2d\,w_{d,i,h}\hsparen{s,y}}{1+\hsabs{y}^2}\dott
\end{equation}}
\argument{
 \lref{comparison-inequality}; \lref{comparison-contact};
 the fact that for all $d\in\N$, $y\in\R^d$ it holds that
 $2d+2L_{1+\rho+e^{\ell T}G_1}\hsabs{y}\le\hsparen{2d+L_{1+\rho+e^{\ell T}G_1}}\hsparen{1+\hsabs{y}^2}<\lambda_d\hsparen{1+\hsabs{y}^2}$;
}{that for all $d\in\N$, $i\in\hsset{-1,0,1}$, $h\in\R^d$ it holds that
\begin{equation}\llabel{comparison-conclusion}
 \sup_{t\in\hsbrackets{0,T},\,x\in\R^d}w_{d,i,h}\hsparen{t,x}\le0\dott
\end{equation}}
\argument{
 \lref{comparison-functions}; \lref{comparison-conclusion};
}{\cref{thm:cost:dissipative.bounds}\dott}
\startnewargseq
\argument{
 \cref{thm:cost:dissipative.bounds}; \lref{projection}; \lref{projected-solutions};
 the assumption that $\ell\ge0$;
}{that for all $d\in\N$, $a\in\hsclosedopen{0,\infty}$, $t\in\hsopenclosed{0,T}$, $x\in\R^d$ it holds that
$\hsabs{\hsparen{\grad[x]{u_d}}\hsparen{t,x}}\le e^{\ell t}G_1<1+e^{\ell T}G_1$ and
\begin{equation}\llabel{inactive-projection}
 Q_{d,a}\hsparen{u_d\hsparen{t,x},\hsparen{\grad[x]{u_d}}\hsparen{t,x}}
 =\hsparen{u_d\hsparen{t,x},\hsparen{\grad[x]{u_d}}\hsparen{t,x}}\dott
\end{equation}}
\argument{
 \cref{def:analytic:mild-h.identity}; \lref{projected-solutions}; \lref{restart};
 \lref{projected-equation}; \lref{inactive-projection};
}{\cref{thm:cost:dissipative.existence,thm:cost:dissipative.regularity}\dott}
\startnewargseq
\argument{
 \cref{def:analytic:mild-h.identity}; \cref{thm:cost:dissipative.existence};
 \lref{projection}; \lref{inactive-projection};
}{that for all $d\in\N$, $v=\hsparen{v\hsparen{t,x}}_{\hsparen{t,x}\in\hsbrackets{0,T}\times\R^d}
\in C\hsparen{\hsbrackets{0,T}\times\R^d,\R}$, $a\in\hsclosedopen{0,\infty}$
with the property that $v$ is a \mildsolution\ solution of $\hsparen{F_d,g_d}$
and with $\sup_{t\in\hsopenclosed{0,T},\,x\in\R^d}
\hsabs{\hsparen{v\hsparen{t,x},\hsparen{\grad[x]{v}}\hsparen{t,x}}}\le a$ it holds that
\begin{equation}\llabel{common-projection}
 \hsset{u_d,v}\subseteq\hsset[\big]{q\in C\hsparen{\hsbrackets{0,T}\times\R^d,\R}\colon
 q\text{ is a \mildsolution\ solution of }\hsparen{F_d\circ Q_{d,a},g_d}}\dott
\end{equation}}
\argument{
 the assumption that for all $d\in\N$, $x,y\in\R^d$ it holds that
 $\hsabs{g_d\hsparen{x}}\le G_0$ and $\hsabs{g_d\hsparen{x}-g_d\hsparen{y}}\le G_1\hsabs{x-y}$;
 \lref{projection-bounds}; \lref{common-projection};
 the fact that for all $d\in\N$, $a\in\hsclosedopen{0,\infty}$, $t\in\hsbrackets{0,T}$,
 $x\in\R^d$, $z\in\R^{d+1}$ it holds that
 $\spacetimeextension{F_d\circ Q_{d,a}}\hsparen{t,x,z}=\hsparen{F_d\circ Q_{d,a}}\hsparen{z}$ and
 $\lipconstant\hsparen{\spacetimeextension{F_d\circ Q_{d,a}}\hsparen{t,\cdot,z}}=0$;
 the fact that for all $d\in\N$, $v=\hsparen{v\hsparen{t,x}}_{\hsparen{t,x}\in\hsbrackets{0,T}\times\R^d}
 \in C\hsparen{\hsbrackets{0,T}\times\R^d,\R}$ with the property that
 $v$ is a \mildsolution\ solution of $\hsparen{F_d,g_d}$ it holds that
 $\sup_{t\in\hsopenclosed{0,T},\,x\in\R^d}
 \hsabs{\hsparen{v\hsparen{t,x},\hsparen{\grad[x]{v}}\hsparen{t,x}}}<\infty$;
 \cref{prop:analytic:solution-h.uniqueness} in \cref{prop:analytic:solution-h}
 (applied for every $d\in\N$, $a\in\hsclosedopen{0,\infty}$ with
 $d\curvearrowleft d$, $T\curvearrowleft T$, $L_1\curvearrowleft L_0$, $L_2\curvearrowleft L_{1+\rho+2a+e^{\ell T}G_1}$,
 $L_3\curvearrowleft0$, $L_4\curvearrowleft G_0$, $L_5\curvearrowleft G_1$,
 $F\curvearrowleft F_d\circ Q_{d,a}$, $g\curvearrowleft g_d$ in the notation of \cref{prop:analytic:solution-h});
}{\cref{thm:cost:dissipative.uniqueness}\dott}
\startnewargseq
\argument{
 \cref{thm:cost:dissipative.bounds}; \lref{inactive-projection};
 the assumption that $\ell\ge0$;
}{that for all $d\in\N$, $t\in\hsopenclosed{0,T}$, $x\in\R^d$ it holds that
\begin{equation}\llabel{attained-region}
 \hsabs{\hsparen{u_d\hsparen{t,x},\hsparen{\grad[x]{u_d}}\hsparen{t,x}}}
 \le\hsabs{u_d\hsparen{t,x}}+\hsabs{\hsparen{\grad[x]{u_d}}\hsparen{t,x}}
 \le \rho+e^{\ell T}G_1\dott
\end{equation}}
\argument{
 the assumption that for all $d\in\N$, $x,y\in\R^d$ it holds that
 $\hsabs{g_d\hsparen{x}}\le G_0$ and $\hsabs{g_d\hsparen{x}-g_d\hsparen{y}}\le G_1\hsabs{x-y}$;
 \lref{eq:cost:dissipative-local};
 the assumption that for all $d,m\in\N$, $\omega\in\Omega$, $x\in\R^d$, $z\in\R^{d+1}$ it holds that
 $\hsparen{\phi_{\hsparen{d,1}}\hsparen{\omega,m},\phi_{\hsparen{d,2}}\hsparen{\omega,m},
\phi_{\hsparen{d,3}}\hsparen{\omega,x},\phi_{\hsparen{d,4}}\hsparen{\omega,z}}
=\coord{\omega}{m}\mathbin{\tupleconcat}\hsparen{g_d\hsparen{x},F_d\hsparen{z}}$;
 \lref{oracle-dictionary};
 \cref{thm:cost:dissipative.existence}; \lref{attained-region};
 the fact that for all $d\in\N$, $a,\eta\in\hsparen{0,\infty}$, $\varepsilon\in\hsopenclosed{0,1}$ it holds that
 $a\hsparen{d+1}^2\varepsilon^{-\hsparen{6+\eta}}\le4ad^2\varepsilon^{-\hsparen{6+\eta}}$;
 \cref{cor:cost:local.finite,cor:cost:local.error,cor:cost:local.output,cor:cost:local.calls,cor:cost:local.optimized}
 in \cref{cor:cost:local}
 (applied for every $\eta\in\hsparen{0,\infty}$ with
 $T\curvearrowleft T$, $G_0\curvearrowleft G_0$, $G_1\curvearrowleft G_1$,
 $\mathfrak r\curvearrowleft \rho+e^{\ell T}G_1$,
 $\hsparen{L_R,K_R}_{R\in\R}\curvearrowleft\hsparen{L_R,K_R}_{R\in\R}$,
 $\hsparen{g_d,F_d,u_d}_{d\in\N}\curvearrowleft\hsparen{g_d,F_d,u_d}_{d\in\N}$,
 $\hsparen{\Omega,\mathcal S,\Prob}\curvearrowleft\hsparen{\Omega,\mathcal S,\Prob}$,
 $\hsparen{D_{\hsparen{d,i}},\phi_{\hsparen{d,i}},\psi_{\hsparen{d,i}}}_{d\in\N,\,i\in\hsset{1,2,3,4}}
 \allowbreak\curvearrowleft\allowbreak
 \hsparen{D_{\hsparen{d,i}},\phi_{\hsparen{d,i}},\psi_{\hsparen{d,i}}}_{d\in\N,\,i\in\hsset{1,2,3,4}}$,
 $\hsparen{\mathcal D_d}_{d\in\N}\curvearrowleft\hsparen{\mathcal D_d}_{d\in\N}$,
 $\theta\curvearrowleft1/2$, $\eta\curvearrowleft\eta$
 in the notation of \cref{cor:cost:local});
}{\cref{thm:cost:dissipative.approximation}\dott}
\end{aproof}

\begin{athm}{corollary}{cor:cost:dissipative-examples}
Assume \cref{set:cost:work}, let $T\in\hsparen{0,\infty}$, $G_0,G_1\in\R$,
$m\in\N$, $\rho=\max\hsset{1,G_0}$,
for every $R\in\R$ let $L_R,K_R\in\R$,
for every $d\in\N$ let $g_d\in C\hsparen{\R^d,\R}$ satisfy for all $x,y\in\R^d$ that
$\hsabs{g_d\hsparen{x}}\le G_0$ and
$\hsabs{g_d\hsparen{x}-g_d\hsparen{y}}\le G_1\hsabs{x-y}$,
let $H_d\in C^1\hsparen{\R^d,\R}$ satisfy for all $R\in\hsclosedopen{1,\infty}$, $p,q\in\R^d$
with $\max\hsset{\hsabs{p},\hsabs{q}}\le R$ that
\begin{equation}\llabel{hamiltonian-bounds}
 H_d\hsparen{0}=0,\qquad
 \hsabs{\hsparen{\grad{H_d}}\hsparen{p}}\le L_R,\qquad\text{and}\qquad
 \hsabs{\hsparen{\grad{H_d}}\hsparen{p}-\hsparen{\grad{H_d}}\hsparen{q}}\le K_R\hsabs{p-q},
\end{equation}
and let $Q_d\in\R^{d\times d}$,
assume for all $d\in\N$, $p\in\R^d$ that
\begin{equation}\llabel{matrix-bounds}
 \hsparen{Q_d}^{\mathsf T}=Q_d,\qquad
 p^{\mathsf T}Q_dp\ge0,\qquad\text{and}\qquad
 \sup\nolimits_{j\in\N}\operatornorm{Q_j}_{\op}<\infty,
\end{equation}
for every $d\in\N$ let $\Phi_d^{1},\Phi_d^{2}\in C^1\hsparen{\R\times\R^d,\R}$
satisfy for all $y\in\R$, $p\in\R^d$ that
\begin{equation}\llabel{nonlinearities}
 \Phi_d^{1}\hsparen{y,p}=y-y^{2m+1}+H_d\hsparen{p}
 \qquad\text{and}\qquad
 \Phi_d^{2}\hsparen{y,p}=y-y^3\hsparen{1+p^{\mathsf T}Q_dp}+H_d\hsparen{p}
\end{equation}
and let $F_d=\hsparen{F_d\hsparen{y,p}}_{\hsparen{y,p}\in\R\times\R^d}
\in\hsset{\Phi_d^{1},\Phi_d^{2}}$,
let $\Omega=\hsparen{\R\times\hsbrackets{0,1}}^\N$, $\mathcal S=\mathcal B\hsparen{\Omega}$,
$\Prob=\hsparen{\mathcal N\hsparen{0,1}\otimes\operatorname{Unif}\hsparen{\hsbrackets{0,1}}}^{\otimes\N}$,
for every $d\in\N$ let $D_{\hsparen{d,1}}=\N$, $D_{\hsparen{d,2}}=\N$,
$D_{\hsparen{d,3}}=\R^d$, $D_{\hsparen{d,4}}=\R^{d+1}$,
for every $d\in\N$, $i\in\hsset{1,2,3,4}$ let
$\phi_{\hsparen{d,i}}\colon\Omega\times D_{\hsparen{d,i}}\to\R$ and
$\psi_{\hsparen{d,i}}\colon\Omega\times D_{\hsparen{d,i}}\to\hsset{1}$ be functions,
assume for all $d,j\in\N$, $\omega=\hsparen{\omega_1,\omega_2,\ldots}\in\Omega$,
$x\in\R^d$, $z\in\R^{d+1}$ that
\begin{equation}\llabel{oracles}
 \hsparen{\phi_{\hsparen{d,1}}\hsparen{\omega,j},\phi_{\hsparen{d,2}}\hsparen{\omega,j},
 \phi_{\hsparen{d,3}}\hsparen{\omega,x},\phi_{\hsparen{d,4}}\hsparen{\omega,z}}
 =\coord{\omega}{j}\mathbin{\tupleconcat}\hsparen{g_d\hsparen{x},F_d\hsparen{z}},
\end{equation}
and for every $d\in\N$ let
\begin{equation}\llabel{oracle-dictionary}
 \mathcal D_d=\hsparen[\Bigg]{\begin{aligned}
 &\hsparen{1,1,D_{\hsparen{d,1}},\phi_{\hsparen{d,1}},\psi_{\hsparen{d,1}}},
 \hsparen{1,1,D_{\hsparen{d,2}},\phi_{\hsparen{d,2}},\psi_{\hsparen{d,2}}},\\
 &\hsparen{d,1,D_{\hsparen{d,3}},\phi_{\hsparen{d,3}},\psi_{\hsparen{d,3}}},
 \hsparen{d+1,1,D_{\hsparen{d,4}},\phi_{\hsparen{d,4}},\psi_{\hsparen{d,4}}}
 \end{aligned}}\ifnocf.
\end{equation}
\cfload[.]
Then there exist $u_d=\hsparen{u_d\hsparen{t,x}}_{\hsparen{t,x}\in\hsbrackets{0,T}\times\R^d}
\in C\hsparen{\hsbrackets{0,T}\times\R^d,\R}$, $d\in\N$, such that
\begin{enumerate}[label=(\roman*),noitemsep]
\item\llabel{existence} it holds for all $d\in\N$ that $u_d$ is a \mildsolution\ solution of $\hsparen{F_d,g_d}$,
\item\llabel{regularity} it holds for all $d\in\N$, $t\in\hsopenclosed{0,T}$, $x\in\R^d$ that
$u_d\vert_{\hsopenclosed{0,T}\times\R^d}\in C^{1,2}\hsparen{\hsopenclosed{0,T}\times\R^d,\R}$,
$\hsabs{\hsparen{\grad[x]{u_d}}\hsparen{t,x}}\le e^tG_1$, $u_d\hsparen{0,x}=g_d\hsparen{x}$, and
\begin{equation}\llabel{eq:cost:dissipative-pde}
 \hsparen{\partial_t u_d}\hsparen{t,x}
 =\hsparen{\Delta_x u_d}\hsparen{t,x}
 +F_d\hsparen{u_d\hsparen{t,x},\hsparen{\grad[x]{u_d}}\hsparen{t,x}},
\end{equation}
\item\llabel{uniqueness} it holds for all $d\in\N$, $v\in C\hsparen{\hsbrackets{0,T}\times\R^d,\R}$
with the property that $v$ is a \mildsolution\ solution of $\hsparen{F_d,g_d}$ that $v=u_d$,
\item\llabel{bounds} it holds for all $d\in\N$, $t\in\hsbrackets{0,T}$ that
$\supnorm{u_d\hsparen{t,\cdot}}_\infty\le \rho$ and
$\lipconstant\hsparen{u_d\hsparen{t,\cdot}}\le e^tG_1$, and
\item\llabel{approximation} for all $\eta\in\hsparen{0,\infty}$ there exists $c\in\hsparen{0,\infty}$ such that
for all $d\in\N$, $\varepsilon\in\hsopenclosed{0,1}$ there exist a measurable
$\mathcal U_{d,\varepsilon}\colon\R^d\times\Omega\to\R$ and
$\mathcal T_{d,\varepsilon}\in\programspace\hsparen{\Omega,\mathcal D_d,1}$
with $\coord{\mathcal T_{d,\varepsilon}}{3}\ge d$ such that
\begin{enumerate}[label=(\alph*),noitemsep]
\item\llabel{finite} it holds that $\mathcal U_{d,\varepsilon}$ has a \finiteseed,
\item\llabel{accuracy} it holds that
$\sup_{x\in\R^d}\LpNorm{\mathcal U_{d,\varepsilon}\hsparen{x}-u_d\hsparen{T,x}}_{L^2\hsparen{\Prob;\R}}\le\varepsilon$, and
\item\llabel{evaluation} for all $x\in\R^d$, $\omega\in\Omega$ there exists
$\hsparen{r,q,V,\mu,t}\in\registerrun\hsparen{\mathcal T_{d,\varepsilon},
 x\mathbin{\tupleconcat}\mathop{\tupleconcat}\nolimits_{j=1}^{\coord{\mathcal T_{d,\varepsilon}}{3}-d}\hsparen{0},\omega}$
such that
$\operatorname{sel}_{\coord{\mathcal T_{d,\varepsilon}}{3},1}\hsparen{V\hsparen{r},\coord{\mathcal T_{d,\varepsilon}}{6}}
=\hsparen{\mathcal U_{d,\varepsilon}\hsparen{x,\omega}}$ and
\begin{equation}\llabel{eq:cost:dissipative-result}
 \#\hsset{j\in\N_0\cap\hsclosedopen{0,r}\colon t\hsparen{j}\ne0}
 \le\work\hsparen[\Big]{\mathop{\tupleconcat}\nolimits_{j=1}^r\hsparen{\mu\hsparen{j-1}}}
 \le cd^2\varepsilon^{-\hsparen{6+\eta}}.
\end{equation}
\end{enumerate}
\end{enumerate}
\cfout
\end{athm}
\begin{aproof}
\csname @cref@compressfalse\endcsname
Throughout this proof let $A=\sup_{d\in\N}\operatornorm{Q_d}_{\op}$
and for every $R\in\R$ let
\begin{equation}\llabel{extension-lipschitz}
 \mathbf L_R=1+\hsparen{2m+1}\hsparen{\max\hsset{1,R}}^{2m}
 +L_{\max\hsset{1,R}}+5A\hsparen{\max\hsset{1,R}}^4,
\end{equation}
\begin{equation}\llabel{extension-modulus}
 \text{and}\qquad
 \mathbf K_R=2m\hsparen{2m+1}\hsparen{\max\hsset{1,R}}^{2m-1}
 +K_{\max\hsset{1,R}}+20A\hsparen{\max\hsset{1,R}}^3\ifnocf.
\end{equation}
\cfload[.]
\startnewargseq
\argument{
 \lref{hamiltonian-bounds}; \lref{matrix-bounds};
 \lref{extension-lipschitz}; \lref{extension-modulus};
 the assumption that $m\in\N$;
 the fact that for all $R\in\R$ it holds that $\max\hsset{1,R}\ge1$;
 the fact that for all $d\in\N$ it holds that $\operatornorm{Q_d}_{\op}\ge0$;
}{that $A\in\hsclosedopen{0,\infty}$ and that for all $R\in\R$ it holds that
\begin{equation}\llabel{extension-bounds}
 \mathbf L_R\ge0\qquad\text{and}\qquad\mathbf K_R\ge0\dott
\end{equation}}
\argument{
 \lref{matrix-bounds}; \lref{nonlinearities};
 the product rule;
}{that for all $d\in\N$, $y\in\R$, $p\in\R^d$ it holds that
$\hsparen{\grad{\Phi_d^{1}}}\hsparen{y,p}
=\hsparen{1-\hsparen{2m+1}y^{2m},\hsparen{\grad{H_d}}\hsparen{p}}$ and
\begin{equation}\llabel{joint-gradient}
 \hsparen{\grad{\Phi_d^{2}}}\hsparen{y,p}
 =\hsparen[\big]{1-3y^2\hsparen{1+p^{\mathsf T}Q_dp},\hsparen{\grad{H_d}}\hsparen{p}-2y^3Q_dp}\dott
\end{equation}}
\argument{
 \lref{hamiltonian-bounds}; \lref{matrix-bounds};
 \lref{nonlinearities};
 \lref{joint-gradient};
 the assumption that for all $d\in\N$ it holds that $F_d\in\hsset{\Phi_d^{1},\Phi_d^{2}}$;
 the fact that $\rho=\max\hsset{1,G_0}\ge1$;
}{that for all $d\in\N$, $y\in\R$, $p\in\R^d$ it holds that
$F_d\hsparen{0,0}=0$, $F_d\hsparen{\rho,0}=-F_d\hsparen{-\rho,0}\le\max\hsset{\rho-\rho^{2m+1},\rho-\rho^3}\le0$, and
\begin{equation}\llabel{reaction-signs}
 \hsparen{\partial_y F_d}\hsparen{y,p}
 \le\max\hsset[\big]{1-\hsparen{2m+1}y^{2m},1-3y^2\hsparen{1+p^{\mathsf T}Q_dp}}\le1\dott
\end{equation}}
\argument{
 \lref{matrix-bounds};
 the fact that for all $d\in\N$, $p\in\R^d$ it holds that
 $\hsabs{Q_dp}\le\operatornorm{Q_d}_{\op}\hsabs{p}\le A\hsabs{p}$;
 the Cauchy--Schwarz inequality;
}{that for all $d\in\N$, $R\in\hsclosedopen{1,\infty}$, $p,q\in\R^d$
with $\max\hsset{\hsabs{p},\hsabs{q}}\le R$ it holds that
$\hsabs{Q_dp}\le AR$, $\hsabs{Q_d\hsparen{p-q}}\le A\hsabs{p-q}$, $0\le p^{\mathsf T}Q_dp\le AR^2$, and
\begin{equation}\llabel{quadratic-modulus}
 \hsabs{p^{\mathsf T}Q_dp-q^{\mathsf T}Q_dq}
 =\hsabs{\hsparen{p+q}^{\mathsf T}Q_d\hsparen{p-q}}\le2AR\hsabs{p-q}\dott
\end{equation}}
\argument{
 \lref{quadratic-modulus};
 the fact that for all $R\in\hsclosedopen{1,\infty}$, $y,a\in\hsbrackets{-R,R}$, $k\in\N$ it holds that
 $\hsabs{y^k-a^k}\le kR^{k-1}\hsabs{y-a}$;
 the triangle inequality;
}{that for all $d\in\N$, $R\in\hsclosedopen{1,\infty}$, $y,a\in\R$, $p,q\in\R^d$
with $\max\hsset{\hsabs{\hsparen{y,p}},\hsabs{\hsparen{a,q}}}\le R$ it holds that
\begin{equation}\llabel{scalar-product-modulus}
 \hsabs{y^2p^{\mathsf T}Q_dp-a^2q^{\mathsf T}Q_dq}
 \le2AR^3\hsparen{\hsabs{y-a}+\hsabs{p-q}}
 \le4AR^3\hsabs{\hsparen{y-a,p-q}}
\end{equation}
\begin{equation}\llabel{vector-product-modulus}
 \text{and}\qquad
 \hsabs{y^3Q_dp-a^3Q_dq}
 \le AR^3\hsparen{3\hsabs{y-a}+\hsabs{p-q}}
 \le4AR^3\hsabs{\hsparen{y-a,p-q}}\dott
\end{equation}}
\argument{
 \lref{hamiltonian-bounds}; \lref{extension-lipschitz}; \lref{extension-modulus};
 \lref{joint-gradient}; \lref{quadratic-modulus};
 \lref{scalar-product-modulus}; \lref{vector-product-modulus};
 the fact that for all $R\in\hsclosedopen{1,\infty}$, $y,a\in\hsbrackets{-R,R}$, $k\in\hsset{2,2m}$ it holds that
 $k+1\le2m+1$ and $\hsabs{y^k-a^k}\le kR^{k-1}\hsabs{y-a}\le2mR^{2m-1}\hsabs{y-a}$;
 the triangle inequality;
}{that for all $d\in\N$, $i\in\hsset{1,2}$, $R\in\hsclosedopen{1,\infty}$, $y,a\in\R$, $p,q\in\R^d$
with $\max\hsset{\hsabs{\hsparen{y,p}},\hsabs{\hsparen{a,q}}}\le R$ it holds that
$\hsabs{\hsparen{\grad{\Phi_d^{i}}}\hsparen{y,p}}
\le 1+\hsparen{2m+1}R^{2m}+L_R+5AR^4=\mathbf L_R$ and
\begin{equation}\llabel{example-local-modulus}
 \hsabs[\big]{\hsparen{\grad{\Phi_d^{i}}}\hsparen{y,p}-\hsparen{\grad{\Phi_d^{i}}}\hsparen{a,q}}
 \le\mathbf K_R\hsabs{\hsparen{y-a,p-q}}\dott
\end{equation}}
\argument{
 the assumption that for all $d\in\N$, $x,y\in\R^d$ it holds that
 $\hsabs{g_d\hsparen{x}}\le G_0$ and $\hsabs{g_d\hsparen{x}-g_d\hsparen{y}}\le G_1\hsabs{x-y}$;
 \lref{matrix-bounds}; \lref{oracles}; \lref{oracle-dictionary};
 \lref{extension-bounds}; \lref{reaction-signs}; \lref{example-local-modulus};
 the assumption that $T>0$;
 the assumption that for all $d\in\N$ it holds that $g_d\in C\hsparen{\R^d,\R}$ and
 $F_d\in\hsset{\Phi_d^{1},\Phi_d^{2}}$;
 the fact that for all $d\in\N$ it holds that $F_d\in C^1\hsparen{\R\times\R^d,\R}$;
 the fact that $\rho=\max\hsset{1,G_0}\ge G_0$;
 \cref{thm:cost:dissipative.existence,thm:cost:dissipative.regularity,thm:cost:dissipative.uniqueness,thm:cost:dissipative.bounds,thm:cost:dissipative.approximation}
 in \cref{thm:cost:dissipative} (applied with
 $T\curvearrowleft T$, $G_0\curvearrowleft G_0$, $G_1\curvearrowleft G_1$,
 $\ell\curvearrowleft1$, $\rho\curvearrowleft\rho$,
 $\hsparen{L_R}_{R\in\R}\curvearrowleft\hsparen{\mathbf L_R}_{R\in\R}$,
 $\hsparen{K_R}_{R\in\R}\curvearrowleft\hsparen{\mathbf K_R}_{R\in\R}$,
 $\hsparen{g_d}_{d\in\N}\curvearrowleft\hsparen{g_d}_{d\in\N}$,
 $\hsparen{F_d}_{d\in\N}\curvearrowleft\hsparen{F_d}_{d\in\N}$,
 $\hsparen{\Omega,\mathcal S,\Prob}\curvearrowleft\hsparen{\Omega,\mathcal S,\Prob}$,
 $\hsparen{D_{\hsparen{d,i}},\phi_{\hsparen{d,i}},\psi_{\hsparen{d,i}}}_{d\in\N,\,i\in\hsset{1,2,3,4}}
 \curvearrowleft\allowbreak\hsparen{D_{\hsparen{d,i}},\phi_{\hsparen{d,i}},\psi_{\hsparen{d,i}}}_{d\in\N,\,i\in\hsset{1,2,3,4}}$,
 $\hsparen{\mathcal D_d}_{d\in\N}\curvearrowleft\hsparen{\mathcal D_d}_{d\in\N}$
 in the notation of \cref{thm:cost:dissipative});
}{\cref{cor:cost:dissipative-examples.existence,cor:cost:dissipative-examples.regularity,cor:cost:dissipative-examples.uniqueness,cor:cost:dissipative-examples.bounds,cor:cost:dissipative-examples.approximation}\dott}
\end{aproof}

\subsection{RLP approximations for selected example partial differential equations}
\label{sec:implementation}
\label{sec:implementation:certified-applications}

In this subsection we analyze a variant of the \RLP\ method for eight families of semilinear heat \PDEs\ indexed by $i\in\{1,\ldots,8\}$.
Here we assume that we can also evaluate the first derivatives of the initial value and the nonlinearity, which allows us to compute the gradient lift $\mathbf k_{i,d}$ and the coefficient $H_{i,d}$ directly (cf.\ \cref{prop:oracle:derivative-modules} above).
In \cref{cor:implementation:budget-clock} below we prove that $c(d+1)\varepsilon^{-9}$ operations in exact arithmetic suffice to approximate $u_{i,d}(1,x)$ with root mean square error at most $\varepsilon$.

\begin{athm}{corollary}{cor:implementation:budget-clock}
Assume \cref{set:cost:allocation}, assume $I=\hsset{1,2,\ldots,8}$, $n=T=1$, and $A=4$,
let $E=\hsparen{\R\times\hsparen{0,1}}^\N$,
assume for all $i\in I$ that
\begin{equation}\llabel{switches}
 \chi_{i,1}=1\qquad\text{and}\qquad
 \chi_{i,2}=\chi_{i,3}=\mathbf1_{\hsset{1,2,\ldots,7}}\hsparen{i},
\end{equation}
for every $d\in\N$ let $D_d=\hsbrackets{0,1}\times\R^d$,
$\mathbf a_d=\hsparen{d^{-1/2},\ldots,d^{-1/2}}\in\R^d$,
let $L_d\colon\R^d\to\R$, $B_d\colon\R^d\to\R$, and $S_d\colon\R^d\to\R$ satisfy for all $x=\hsparen{x_1,\ldots,x_d}\in\R^d$ that
\begin{equation}\llabel{modes}
 L_d\hsparen{x}=\sin\hsparen{\hsinner{\mathbf a_d,x}},\qquad
 \textstyle B_d\hsparen{x}=\frac1d\sum_{k=1}^d\cos\hsparen{x_k},
 \qquad\text{and}\qquad S_d\hsparen{x}=\frac1{\sqrt d}\sum_{k=1}^d\sin\hsparen{x_k},
\end{equation}
let $\rho_d=\hsparen{\rho_d\hsparen{t,x}}_{\hsparen{t,x}\in D_d}\colon D_d\to\R$
and $f_d\colon D_d\to\R$ satisfy for all $\hsparen{t,x}\in D_d$ that
$\rho_d\hsparen{t,x}=e^{-0.4t}\hsparen{0.3L_d\hsparen{x}+0.1B_d\hsparen{x}}$ and
\begin{equation}\llabel{forcing}
 f_d\hsparen{t,x}=0.6\rho_d\hsparen{t,x}-0.3\sin\hsparen{\rho_d\hsparen{t,x}}
 -0.2\hsinner{\mathbf a_d,\hsparen{\grad[x]{\rho_d}}\hsparen{t,x}},
\end{equation}
and let $\mathfrak C_d\colon\R^{d+1}\to\R^{d+1}$ satisfy for all $z\in\R^{d+1}$ with $\hsabs{z}\le3$ that
\begin{equation}\llabel{clamp}
 \mathfrak C_d\hsparen{z}=z,\qquad \lipconstant\hsparen{\mathfrak C_d}\le1,
 \qquad\text{and}\qquad \supnorm{\mathfrak C_d}_\infty\le\hsparen[\Big]{\frac{343}{27}}^{1/2},
\end{equation}
for every $i\in I$, $d\in\N$ let $g_{i,d}\colon\R^d\to\R$
and $F_{i,d}=\hsparen{F_{i,d}\hsparen{t,x,\hsparen{y,p}}}_{\hsparen{t,x,y,p}\in D_d\times\R\times\R^d}
\colon D_d\times\R^{d+1}\to\R$ satisfy for all $\hsparen{t,x}\in D_d$, $y\in\R$, $p\in\R^d$ that
\begin{equation}\llabel{initial-data}
 g_{i,d}\hsparen{x}=
 \begin{cases}
 0.25+0.35L_d\hsparen{x}+0.1B_d\hsparen{x}&\colon i\in\hsset{1,2}\\
 0.25+0.35L_d\hsparen{x}&\colon i\in\hsset{3,4,7}\\
 0.6\tanh\hsparen{S_d\hsparen{x}}&\colon i\in\hsset{5,6}\\
 0.3L_d\hsparen{x}+0.1B_d\hsparen{x}&\colon i=8
 \end{cases}
\end{equation}
\begin{equation}\llabel{sources}
 \text{and}\qquad F_{i,d}\hsparen{t,x,\hsparen{y,p}}=
 \begin{cases}
 0&\colon i=1\\
 0.4\hsinner{\mathbf a_d,p}-0.2y&\colon i=2\\
 y-y^3&\colon i=3\\
 -y\hsinner{\mathbf a_d,p}&\colon i=4\\
 \frac{\hsabs{p}^2}{2}&\colon i=5\\
 \tanh\hsparen{y}\hsabs{p}^2&\colon i=6\\
 0.3\hsparen{y-y^3}+\frac{\hsabs{p}^2}{2}&\colon i=7\\
 0.3\sin\hsparen{y}+0.2\hsinner{\mathbf a_d,p}+f_d\hsparen{t,x}&\colon i=8
 \end{cases}
\end{equation}
and let $\mathbf k_{i,d}\colon\R^d\to\R^{d+1}$ and $H_{i,d}\colon D_d\times\R^{d+1}\to\R^{2d+1}$
satisfy for all $\hsparen{t,x}\in D_d$, $w=\hsparen{w_1,w_2}\in\R\times\R^d$ that
$\mathbf k_{i,d}\hsparen{x}=\hsparen{g_{i,d}\hsparen{x},\hsparen{\grad{g_{i,d}}}\hsparen{x}}$ and
\begin{equation}\llabel{lift}
 H_{i,d}\hsparen{t,x,w}
 =\hsparen{\grad[p]{F_{i,d}}}\hsparen{t,x,w}\mathbin{\tupleconcat}\hsparen{F_{i,d}\hsparen{t,x,w}}
 \mathbin{\tupleconcat}\hsparen[\big]{\hsparen{\grad[x]{F_{i,d}}}\hsparen{t,x,w}
 +\hsparen{\partial_y F_{i,d}}\hsparen{t,x,w}w_2},
\end{equation}
assume for all $i\in I$, $d,N\in\N$, $\hsparen{t,x}\in D_d$, $h,G\in\R^d$,
$z\in\R^{d+1}$, $\eta=\hsparen{\hsparen{r_1,s_1},\hsparen{r_2,s_2},\ldots}\in E$
with $G=\hsparen{r_1,r_2,\ldots,r_d}$ that
\begin{equation}\llabel{heat-observations}
 \phi_{i,d,N}\hsparen{t,x,\eta}
 =\frac{\mathbf k_{i,d}\hsparen{x+\sqrt{2t}G}+\mathbf k_{i,d}\hsparen{x-\sqrt{2t}G}}2,
 \qquad \psi_{i,d,N}\hsparen{t,x,\eta}=\coord{\phi_{i,d,N}\hsparen{t,x,\eta}}{1},
\end{equation}
\begin{equation}\llabel{mark-observation}
 \varphi_{i,d,N}\hsparen{t,x,h,\eta}
 =2^{-3/2}\hsinner{h,G}
 \hsbrackets[\big]{\mathbf k_{i,d}\hsparen{x+\sqrt{2t}G}-\mathbf k_{i,d}\hsparen{x-\sqrt{2t}G}},
\end{equation}
\begin{equation}\llabel{coefficient}
 \mathbb F_{i,d,N,0}\hsparen{t,x,z,\eta}=H_{i,d}\hsparen{t,x,\mathfrak C_d\hsparen{z}},
 \qquad\text{and}\qquad
 \mathbb F_{i,d,N,1}\hsparen{t,x,z,\eta}=\coord{\mathbb F_{i,d,N,0}\hsparen{t,x,z,\eta}}{d+1},
\end{equation}
and for every $i\in I$, $d,N\in\N$ let $\mathbf v_{i,d,N}\colon D_d\times\Omega\to\R$
and $\mathcal T_{i,d,N}\colon\R^d\times\Omega\to\mathsf{Trace}$ satisfy for all
$\hsparen{t,x}\in D_d$ that
\begin{equation}\llabel{program}
 \mathbf v_{i,d,N}\hsparen{t,x}=\Psi_{i,d,N}\hsparen{x}
 \qquad\text{and}\qquad
 \mathcal T_{i,d,N}\hsparen{x}=\mathsf{record}_{\mathfrak A_{i,d,N}}\hsparen{x}\ifnocf.
\end{equation}
\cfload[.]
Then there exist $\mathfrak c_1,\mathfrak c_2,\mathfrak c_3\in\hsparen{0,\infty}$ and
$u_{i,d}=\hsparen{u_{i,d}\hsparen{t,x}}_{\hsparen{t,x}\in D_d}\in C\hsparen{D_d,\R}$,
$\hsparen{i,d}\in I\times\N$, such that
\begin{enumerate}[label=(\roman*)]
\item\llabel{solution} for all $i\in I$, $d\in\N$ it holds that $u_{i,d}$ is a \mildsolution\ solution of $\hsparen{F_{i,d},g_{i,d}}$,
\item\llabel{evaluation} for all $i\in I$, $d,N\in\N$, $x\in\R^d$, $\omega\in\Omega$ it holds that
$\mathsf{Result}_{\mathfrak A_{i,d,N}}\hsparen{x,\omega}=\hsparen{\mathbf v_{i,d,N}\hsparen{1,x,\omega}}$ and
\begin{equation}\llabel{unit-charges}
 \#\hsset[\big]{j\in\N_0\cap\hsclosedopen{0,\mathsf{length}_{\mathfrak A_{i,d,N}}\hsparen{x,\omega}}\colon
 \mathsf{fee}_{\mathfrak A_{i,d,N}}\hsparen{x,\omega,j}\ge1}
 \le\work\hsparen{\mathcal T_{i,d,N}\hsparen{x,\omega}}<\infty,
\end{equation}
\item\llabel{error-work} for all $i\in I$, $d,N\in\N$ it holds that
$\sup_{x\in\R^d}\LpNorm{\mathbf v_{i,d,N}\hsparen{1,x}-u_{i,d}\hsparen{1,x}}_{L^2\hsparen{\Prob;\R}}\le\mathfrak c_1\,4^{-N/3}$,
\item\llabel{work} for all $i\in I$, $d,N\in\N$ it holds that
$\sup_{x\in\R^d,\,\omega\in\Omega}\work\hsparen{\mathcal T_{i,d,N}\hsparen{x,\omega}}\le\mathfrak c_2\hsparen{d+1}2^{6N}$, and
\item\llabel{accuracy} for all $i\in I$, $d\in\N$, $\varepsilon\in\hsopenclosed{0,1}$ there exists $N\in\N$
such that for all $x\in\R^d$, $\omega\in\Omega$ it holds that
\begin{equation}\llabel{application-work}
 \LpNorm{\mathbf v_{i,d,N}\hsparen{1,x}-u_{i,d}\hsparen{1,x}}_{L^2\hsparen{\Prob;\R}}\le\varepsilon
 \qquad\text{and}\qquad
 \work\hsparen{\mathcal T_{i,d,N}\hsparen{x,\omega}}\le\mathfrak c_3\hsparen{d+1}\varepsilon^{-9}.
\end{equation}
\end{enumerate}
\cfout
\end{athm}
\begin{aproof}
\csname @cref@compressfalse\endcsname
\renewcommand{\creflastconjunction}{, and~}
Throughout this proof let $r=3.6$, let $\tau\colon\hsbrackets{0,1}\to\R$ and $\beta\colon\hsbrackets{0,1}\to\R$ satisfy for all $t\in\hsbrackets{0,1}$ that
\begin{equation}\llabel{basket-heat}
 \tau\hsparen{t}=0.6+0.2725t\qquad\text{and}\qquad
 \beta\hsparen{t}=0.3\hsbrackets[\Big]{\hsparen[\Big]{\frac{1+e^{-4t}}2}^{1/2}+e^{-t}},
\end{equation}
for every $d\in\N$, $\vartheta\in\Theta$ let
$G_d^\vartheta=\hsparen{\xi_{1,0}^\vartheta,\xi_{2,0}^\vartheta,\ldots,\xi_{d,0}^\vartheta}$,
and for every $i\in I$ let $J_i\in\hsparen{\mathcal P\hsparen{\R}}^{\hsbrackets{0,1}}$,
$\mu_i\in\R^{\hsbrackets{0,1}}$, $\mathbf b_i,K_{i,0},K_{i,1}\in\R$ satisfy for all $t\in\hsbrackets{0,1}$ that
\begin{equation}\llabel{bounds}
 \hsparen{J_i\hsparen{t},\mathbf b_i,\mu_i\hsparen{t},K_{i,0},K_{i,1}}=
 \begin{cases}
 \hsparen{\hsbrackets{-0.7,0.7},0.45,0,0,0}&\colon i=1\\
 \hsparen{\hsbrackets{-1.1,1.1},1.1,0.66,0.5,0.45}&\colon i=2\\
 \hsparen{\hsbrackets{-0.1,0.8},0.65,0.4,78.76,39.88}&\colon i=3\\
 \hsparen{\hsbrackets{-0.25,0.75},1.25,0.9375,9,3.6}&\colon i=4\\
 \hsparen{\hsbrackets{-\tau\hsparen{t},\tau\hsparen{t}},0.65,0.23+0.085t,3.75,3.6}&\colon i=5\\
 \hsparen{\hsbrackets{-\tau\hsparen{t},\tau\hsparen{t}},0.65,0.23+0.085t,64,15}&\colon i=6\\
 \hsparen{\hsbrackets{-0.1,0.8},0.6,0.3,21,12}&\colon i=7\\
 \hsparen{\hsbrackets{-1,1},1,0.66,1.2,0.375}&\colon i=8\ifnocf.
 \end{cases}
\end{equation}
\cfload[.]
\startnewargseq
\argument{
 the assumption that for all $d\in\N$ it holds that $\mathbf a_d=\hsparen{d^{-1/2},\ldots,d^{-1/2}}\in\R^d$;
}{that for all $d\in\N$ it holds that
\begin{equation}\llabel{unit-direction}
 \hsabs{\mathbf a_d}^2=\sum_{k=1}^d\frac1d=1\dott
\end{equation}}
\argument{
 \lref{modes}; \lref{forcing}; \lref{initial-data}; \lref{lift};
 \lref{unit-direction};
 the chain rule;
}{that for all $i\in I$, $d\in\N$, $\hsparen{t,x}\in D_d$ it holds that
$\supnorm{\mathbf k_{i,d}}_\infty\le1$ and
\begin{equation}\llabel{initial-bounds}
 \max\hsset[\big]{\hsabs{\rho_d\hsparen{t,x}},\hsabs{\hsparen{\grad[x]{\rho_d}}\hsparen{t,x}},
 \hsabs{\hsparen{\Hess{\rho_d\hsparen{t,\cdot}}}\hsparen{x}\mathbf a_d}}\le0.4\dott
\end{equation}}
\argument{
 \lref{forcing}; \lref{unit-direction}; \lref{initial-bounds};
 the fact that for all $y\in\R$ it holds that $\hsabs{y-\sin\hsparen{y}}\le\hsabs{y}^3/6$
 and $1-\cos\hsparen{y}\le y^2/2$;
 the chain rule;
}{that for all $d\in\N$, $t\in\hsbrackets{0,1}$ it holds that
\begin{equation}\llabel{forcing-bounds}
 \supnorm{f_d}_\infty\le0.2+0.05\hsparen{0.4^3}<0.205
 \qquad\text{and}\qquad
 \lipconstant\hsparen{f_d\hsparen{t,\cdot}}\le0.2+0.15\hsparen{0.4^3}<0.21\dott
\end{equation}}
\argument{
 \lref{sources}; \lref{basket-heat}; \lref{bounds}; \lref{unit-direction}; \lref{forcing-bounds};
 the fact that for all $y\in\hsbrackets{-0.1,0.8}$ it holds that $-0.1\le y-y^3\le0.4$;
 the fact that for all $y\in\hsbrackets{-1,1}$ it holds that $\hsabs{\sin\hsparen{y}}\le0.85$;
 the fact that $\tanh\hsparen{0.6}<0.54$;
 the fact that $1-\hsparen{\tanh\hsparen{0.6}}^2<0.72$;
 the fact that $\tanh\vert_{\hsclosedopen{0,\infty}}$ is concave;
 the fact that for all $t\in\hsbrackets{0,1}$ it holds that
 $\hsparen{0.54+0.72\cdot0.2725t}\hsparen{0.65^2}\le0.23+0.085t$;
}{that for all $i\in I$, $d\in\N$, $\hsparen{t,x}\in D_d$, $y\in J_i\hsparen{t}$, $p\in\R^d$
with $\hsabs{p}\le \mathbf b_i$ it holds that $\hsabs{\hsparen{y,p}}<3$,
$\hsabs{F_{i,d}\hsparen{t,x,\hsparen{y,p}}}\le \mu_i\hsparen{t}\le1$, and
\begin{equation}\llabel{source-bounds}
 i\in\hsset{3,7}\quad\Longrightarrow\quad F_{i,d}\hsparen{t,x,\hsparen{y,p}}\ge-0.1\dott
\end{equation}}
\argument{
 \cref{def:analytic:heat-h.kernel}; \lref{modes};
 \lref{unit-direction};
 the assumption that $\hsparen{\xi_{1,0}^{\hsparen{0}}}_*\hsparen{\Prob}=\mathcal N\hsparen{0,1}$;
 the fact that for all $t\in\hsbrackets{0,1}$, $y\in\R$ it holds that
 $\E\hsbrackets{\cos\hsparen{y+\sqrt{2t}\xi_{1,0}^{\hsparen{0}}}}=e^{-t}\cos\hsparen{y}$;
 the fact that $\exp$ is convex;
}{that for all $d\in\N$, $t\in\hsbrackets{0,1}$ it holds that
\begin{equation}\llabel{heat-modes}
 \heatP_t L_d=e^{-t}L_d,\qquad \heatP_t B_d=e^{-t}B_d,\qquad\text{and}\qquad e^{-t}\le1-0.6t\dott
\end{equation}}
\argument{
 \cref{def:analytic:heat-h.kernel}; \cref{set:cost:allocation.seed-row};
 \lref{modes}; \lref{initial-data};
 the assumption that $\xi_{k,b}^{\vartheta}$, $\hsparen{\vartheta,k,b}\in\Theta\times\N\times\hsset{0,1}$, are independent;
 the assumption that for all $\vartheta\in\Theta$, $k\in\N$ it holds that
 $\hsparen{\xi_{k,0}^{\vartheta}}_*\hsparen{\Prob}=\mathcal N\hsparen{0,1}$;
 the dominated convergence theorem; the chain rule;
}{that for all $i\in\hsset{5,6}$, $d\in\N$, $\hsparen{t,x}\in D_d$,
$k\in\hsset{1,2,\ldots,d}$, $X=\hsparen{X_1,\ldots,X_d}\in\hsparen{\R^d}^{\Omega}$
with $X=x+\sqrt{2t}G_d^{\hsparen{0}}$ it holds that
$\hsabs{\E\hsbrackets{\cos\hsparen{X_k}}}\le e^{-t}$,
$2\E\hsbrackets{\hsparen{\cos\hsparen{X_k}}^2}\le1+e^{-4t}$, and
\begin{equation}\llabel{basket-derivative}
 \coord{\hsparen{\grad{\hsparen{\heatP_tg_{i,d}}}}\hsparen{x}}{k}
 =\frac{0.6}{\sqrt d}\E\hsbrackets[\big]{\hsparen[\big]{1-\hsparen{\tanh\hsparen{S_d\hsparen{X}}}^2}\cos\hsparen{X_k}}\dott
\end{equation}}
\argument{
 \lref{basket-heat}; \lref{basket-derivative};
 the fact that for all $w\in\hsbrackets{0,1}$, $y\in\R$ it holds that $\hsabs{2wy-y}\le\hsabs{y}$;
 the Cauchy--Schwarz inequality;
}{that for all $i\in\hsset{5,6}$, $d\in\N$, $\hsparen{t,x}\in D_d$ it holds that
\begin{equation}\llabel{basket-gradient}
 \hsabs{\hsparen{\grad{\hsparen{\heatP_tg_{i,d}}}}\hsparen{x}}\le\beta\hsparen{t}\dott
\end{equation}}
\argument{
 \lref{basket-heat};
 the fact that $e^{1/4}>\frac{493}{384}>\frac{1000}{779}$;
 the fact that for all $t\in\hsbrackets{0,1}$ it holds that
 $\hsparen{1+e^{-4t}}^{1/2}=\hsabs{\hsparen{1,e^{-2t}}}$;
 the triangle inequality; the fact that $\exp$ is convex;
}{that for all $t\in\hsbrackets{0,1}$ it holds that $\beta\hsparen{0}=0.6$,
$\beta\hsparen{0.25}<0.482$, $\beta\hsparen{0.5}<0.41$, $\beta\hsparen{1}<0.325$, and
\begin{equation}\llabel{chords}
 \beta\hsparen{t}\le
 \begin{cases}
 0.6-0.46t&\colon 0\le t\le0.25\\
 0.555-0.29t&\colon 0.25<t\le0.5\\
 0.495-0.17t&\colon 0.5<t\le1\dott
 \end{cases}
\end{equation}}
\argument{
 \lref{bounds}; \lref{chords};
 the fact that $2\pi^{-1/2}<1.13$;
 the fact that for all $b,c\in\hsparen{0,\infty}$, $t\in\hsbrackets{0,1}$ it holds that
 $b\sqrt t-ct\le\hsbrackets{4c}^{-1}b^2$;
}{that for all $i\in\hsset{5,6}$, $t\in\hsbrackets{0,1}$ it holds that
\begin{equation}\llabel{basket-estimate}
 \begin{aligned}
 \beta\hsparen{t}+\int_0^t\frac{\mu_i\hsparen{s}}{\hsparen{\pi\hsparen{t-s}}^{1/2}}\dd s
 &\le\beta\hsparen{t}+1.13\sqrt t\hsparen[\Big]{0.23+\frac{0.17t}3}\\
 &\le\begin{cases}
 0.6-0.46t+0.276\sqrt t&\colon 0\le t\le0.25\\
 0.555-0.29t+0.292\sqrt t&\colon 0.25<t\le0.5\\
 0.495-0.17t+0.324\sqrt t&\colon 0.5<t\le1
 \end{cases}
 \ \le0.65\dott
 \end{aligned}
\end{equation}}
In the following for every $i\in I$, $d\in\N$ let
$v_{i,d}=\hsparen{v_{i,d,j}\hsparen{t,x}}_{\hsparen{j,t,x}\in\N_0\times D_d}\colon\N_0\times D_d\to\R$,
$\mathfrak z_{i,d}=\hsparen{\mathfrak z_{i,d,j}\hsparen{t,x}}_{\hsparen{j,t,x}\in\N_0\times D_d}\colon\N_0\times D_d\to\R^{d+1}$,
and $\mathfrak h_{i,d}=\hsparen{\mathfrak h_{i,d,j}\hsparen{t,x}}_{\hsparen{j,t,x}\in\N_0\times D_d}\colon\N_0\times D_d\to\R$
satisfy for all $j\in\N_0$, $\hsparen{t,x}\in D_d$ that
\begin{equation}\llabel{picard-pair}
 v_{i,d,0}=0,\qquad
 \mathfrak z_{i,d,j}\hsparen{t,x}=\hsparen{v_{i,d,j}\hsparen{t,x},\hsparen{\grad[x]{v_{i,d,j}}}\hsparen{t,x}},
 \qquad \mathfrak h_{i,d,j}\hsparen{t,x}=F_{i,d}\hsparen{t,x,\mathfrak z_{i,d,j}\hsparen{t,x}},
\end{equation}
\begin{equation}\llabel{picard}
 \text{and}\qquad v_{i,d,j+1}\hsparen{t,x}=\hsparen{\heatP_tg_{i,d}}\hsparen{x}
 +\int_0^t\hsparen{\heatP_{t-s}\mathfrak h_{i,d,j}\hsparen{s,\cdot}}\hsparen{x}\dd s\ifnocf.
\end{equation}
\cfload[.]
We claim that for all $j\in\N_0$, $i\in I$, $d\in\N$, $\hsparen{t,x}\in D_d$, $\alpha\in\hsparen{\N_0}^d$
it holds that
\begin{equation}\llabel{picard-bounds}
 \partial_x^\alpha v_{i,d,j}\in C\hsparen{D_d,\R},\quad
 \supnorm{\partial_x^\alpha v_{i,d,j}}_\infty<\infty,
 \quad
 v_{i,d,j}\hsparen{t,x}\in J_i\hsparen{t},
 \quad\text{and}\quad
 \hsabs{\hsparen{\grad[x]{v_{i,d,j}}}\hsparen{t,x}}\le \mathbf b_i\ifnocf.
\end{equation}
\cfload[.]
We now prove \lref{picard-bounds} by induction on $j\in\N_0$.
For the base case $j=0$:
\startnewargseq
\argument{\lref{basket-heat}; \lref{bounds}; \lref{picard-pair};
}{that for all $i\in I$, $d\in\N$, $\hsparen{t,x}\in D_d$, $\alpha\in\hsparen{\N_0}^d$
it holds that
\begin{equation}\llabel{tube-base}
 \partial_x^\alpha v_{i,d,0}=0,\qquad v_{i,d,0}\hsparen{t,x}=0\in J_i\hsparen{t},
 \qquad\text{and}\qquad \hsabs{\hsparen{\grad[x]{v_{i,d,0}}}\hsparen{t,x}}=0\le \mathbf b_i\dott
\end{equation}}
This proves \lref{picard-bounds} in the base case $j=0$.
For the induction step we assume that there exists $\ell\in\N_0$ which satisfies for all
$i\in I$, $d\in\N$, $\hsparen{t,x}\in D_d$, $\alpha\in\hsparen{\N_0}^d$ that
\begin{equation}\llabel{picard-hypothesis}
 \partial_x^\alpha v_{i,d,\ell}\in C\hsparen{D_d,\R},\quad
 \supnorm{\partial_x^\alpha v_{i,d,\ell}}_\infty<\infty,
 \quad
 v_{i,d,\ell}\hsparen{t,x}\in J_i\hsparen{t},
 \quad\text{and}\quad
 \hsabs{\hsparen{\grad[x]{v_{i,d,\ell}}}\hsparen{t,x}}\le \mathbf b_i\ifnocf.
\end{equation}
\cfload[.]
\startnewargseq
\argument{
 \lref{modes}; \lref{forcing}; \lref{initial-data}; \lref{sources};
 \lref{source-bounds}; \lref{picard-pair}; \lref{picard-hypothesis}; the chain rule;
}{that for all $i\in I$, $d\in\N$, $\hsparen{t,x}\in D_d$, $\alpha\in\hsparen{\N_0}^d$ it holds that
$g_{i,d}\in C^\infty\hsparen{\R^d,\R}$, $\partial_x^\alpha \mathfrak h_{i,d,\ell}\in C\hsparen{D_d,\R}$,
$\supnorm{\partial^\alpha g_{i,d}}_\infty+\supnorm{\partial_x^\alpha \mathfrak h_{i,d,\ell}}_\infty<\infty$, and
\begin{equation}\llabel{picard-source}
 -\mu_i\hsparen{t}\le \mathfrak h_{i,d,\ell}\hsparen{t,x}\le \mu_i\hsparen{t}\dott
\end{equation}}
\argument{
 \cref{def:analytic:heat-h.kernel}; \cref{def:analytic:potential-h.potential};
 \lref{picard}; \lref{picard-source};
 Gaussian integration by parts;
 the fact that for all $d\in\N$, $t\in\hsparen{0,1}$, $x\in\R^d$ with $\hsabs{x}=1$ it holds that
 $\int_{\R^d}\hsparen{4\pi t}^{-d/2}e^{-\hsabs{y}^2/\hsparen{4t}}\hsabs{\hsinner{x,y}}\dd y
 =2\hsparen{t/\pi}^{1/2}$;
 \cref{lem:analytic:heat-differentiation.regularity,lem:analytic:heat-differentiation.derivative,lem:analytic:heat-differentiation.bound}
 in \cref{lem:analytic:heat-differentiation} (applied for every $i\in I$, $d\in\N$ with
 $d\curvearrowleft d$, $T\curvearrowleft1$, $h\curvearrowleft g_{i,d}$,
 $k\curvearrowleft \mathfrak h_{i,d,\ell}\vert_{\hsopenclosed{0,1}\times\R^d}$,
 $u\curvearrowleft v_{i,d,\ell+1}$ in the notation of \cref{lem:analytic:heat-differentiation});
}{that for all $i\in I$, $d\in\N$, $\hsparen{t,x}\in D_d$, $\alpha\in\hsparen{\N_0}^d$ it holds that
\begin{equation}\llabel{regularity-successor}
 \partial_x^\alpha v_{i,d,\ell+1}\in C\hsparen{D_d,\R},\qquad
 \supnorm{\partial_x^\alpha v_{i,d,\ell+1}}_\infty<\infty,
\end{equation}
\begin{equation}\llabel{heat-step}
 \int_0^t\inf_{y\in\R^d}\mathfrak h_{i,d,\ell}\hsparen{s,y}\dd s
 \le v_{i,d,\ell+1}\hsparen{t,x}-\hsparen{\heatP_tg_{i,d}}\hsparen{x}
 \le\int_0^t \mu_i\hsparen{s}\dd s,
\end{equation}
\begin{equation}\llabel{heat-gradient}
 \text{and}\qquad
 \hsabs{\hsparen{\grad[x]{v_{i,d,\ell+1}}}\hsparen{t,x}}
 \le\hsabs{\hsparen{\grad{\hsparen{\heatP_tg_{i,d}}}}\hsparen{x}}
 +\int_0^t\frac{\mu_i\hsparen{s}}{\hsparen{\pi\hsparen{t-s}}^{1/2}}\dd s\dott
\end{equation}}
\argument{
 \lref{modes}; \lref{initial-data}; \lref{bounds}; \lref{source-bounds}; \lref{heat-modes};
 \lref{picard-pair}; \lref{picard-hypothesis}; \lref{picard-source}; \lref{heat-step};
 the fact that for all $t\in\hsbrackets{0,1}$ it holds that
 $0.25-0.35e^{-t}-0.1t\ge-0.1$ and $0.25+0.35e^{-t}+0.4t\le0.79$;
}{that for all $i\in I\backslash\hsset{4,5,6}$, $d\in\N$, $\hsparen{t,x}\in D_d$ it holds that
\begin{equation}\llabel{ordinary-values}
 v_{i,d,\ell+1}\hsparen{t,x}\in J_i\hsparen{t}\dott
\end{equation}}
In the following for every $d\in\N$ let
$W_d=\hsparen{W_d\hsparen{t,x}}_{\hsparen{t,x}\in D_d}\colon D_d\to\R$
satisfy for all $\hsparen{t,x}\in D_d$ that
$W_d\hsparen{t,x}=0.5\hsparen{v_{4,d,\ell}\hsparen{t,x}}^2-0.03125$ \cfload.
\startnewargseq
\argument{
 \lref{sources}; \lref{bounds}; \lref{picard-pair}; \lref{picard-hypothesis}; the chain rule;
}{that for all $d\in\N$, $\hsparen{t,x}\in D_d$ it holds that
\begin{equation}\llabel{burgers-flux}
 \hsabs{W_d\hsparen{t,x}}\le0.25\qquad\text{and}\qquad
 \mathfrak h_{4,d,\ell}\hsparen{t,x}=-\hsinner{\mathbf a_d,\hsparen{\grad[x]{W_d}}\hsparen{t,x}}\dott
\end{equation}}
\argument{
 \cref{def:analytic:heat-h.kernel}; \lref{modes}; \lref{initial-data}; \lref{unit-direction}; \lref{heat-modes};
 \lref{picard}; \lref{picard-hypothesis}; \lref{burgers-flux}; integration by parts;
 the fact that for all $d\in\N$, $s\in\hsparen{0,1}$ it holds that
 $\int_{\R^d}\hsparen{4\pi s}^{-d/2}e^{-\hsabs{y}^2/\hsparen{4s}}\hsabs{\hsinner{\mathbf a_d,y}}\dd y
 =2\hsparen{s/\pi}^{1/2}$;
}{that for all $d\in\N$, $\hsparen{t,x}\in D_d$ it holds that
\begin{equation}\llabel{burgers-value}
 \hsabs{v_{4,d,\ell+1}\hsparen{t,x}-0.25}
 \le0.35e^{-t}+0.5\hsparen[\Big]{\frac{t}{\pi}}^{1/2}
 \le0.35-0.21t+0.3\sqrt t<0.5\dott
\end{equation}}
\argument{
 \lref{modes}; \lref{initial-data}; \lref{bounds}; \lref{unit-direction}; \lref{heat-modes}; \lref{heat-gradient};
 the fact that $2\pi^{-1/2}<1.13$;
}{that for all $i\in I\backslash\hsset{5,6}$, $d\in\N$, $\hsparen{t,x}\in D_d$ it holds that
\begin{equation}\llabel{ordinary-gradients}
 \hsabs{\hsparen{\grad[x]{v_{i,d,\ell+1}}}\hsparen{t,x}}
 \le\begin{cases}
 0.45e^{-t}&\colon i=1\\
 0.45-0.27t+0.746\sqrt t&\colon i=2\\
 0.35-0.21t+0.452\sqrt t&\colon i=3\\
 0.35-0.21t+1.06\sqrt t&\colon i=4\\
 0.35-0.21t+0.339\sqrt t&\colon i=7\\
 0.4-0.24t+0.746\sqrt t&\colon i=8
 \end{cases}
 \ \le \mathbf b_i\dott
\end{equation}}
\argument{
 \cref{def:analytic:heat-h.kernel}; \lref{initial-data}; \lref{basket-heat}; \lref{bounds};
 \lref{basket-gradient}; \lref{basket-estimate}; \lref{picard-source}; \lref{heat-step}; \lref{heat-gradient};
 \lref{ordinary-values}; \lref{burgers-value}; \lref{ordinary-gradients};
 the fact that for all $i\in\hsset{5,6}$, $t\in\hsbrackets{0,1}$ it holds that
 $\int_0^t \mu_i\hsparen{s}\dd s=0.23t+0.0425t^2\le0.2725t$;
}{that for all $i\in I$, $d\in\N$, $\hsparen{t,x}\in D_d$ it holds that
\begin{equation}\llabel{tube-successor}
 v_{i,d,\ell+1}\hsparen{t,x}\in J_i\hsparen{t}
 \qquad\text{and}\qquad
 \hsabs{\hsparen{\grad[x]{v_{i,d,\ell+1}}}\hsparen{t,x}}\le \mathbf b_i\dott
\end{equation}}
\argument{\lref{tube-base}; \lref{regularity-successor}; \lref{tube-successor}; induction;}{\lref{picard-bounds}\dott}
In the following let $\theta\in C^\infty\hsparen{\R,\R}$ satisfy
\begin{equation}\llabel{application-cutoff}
 \mathbf1_{\hsparen{-\infty,4}}\le\theta\le\mathbf1_{\hsparen{-\infty,5}},
\end{equation}
let $\Lambda=100+200\supnorm{\theta'}_\infty$,
$\mathfrak r=\hsbrackets{201^2+\hsparen{1+400\pi^{-1/2}}^2}^{1/2}$,
$\mathfrak b=\max\hsset{1,\Lambda\hsparen{1+\sqrt\pi}}$,
and for every $i\in I$, $d\in\N$ let $\mathfrak F_{i,d}\colon D_d\times\R^{d+1}\to\R$
satisfy for all $\hsparen{t,x}\in D_d$, $z\in\R^{d+1}$ that
\begin{equation}\llabel{application-localization}
 \mathfrak F_{i,d}\hsparen{t,x,z}=\theta\hsparen{\hsabs{z}}F_{i,d}\hsparen{t,x,z}\ifnocf.
\end{equation}
\cfload[.]
\startnewargseq
\argument{
 \lref{modes}; \lref{forcing}; \lref{initial-data}; \lref{sources};
 \lref{application-cutoff}; \lref{application-localization}; the chain rule; the product rule;
}{that for all $i\in I$, $d\in\N$, $t\in\hsbrackets{0,1}$,
$\alpha\in\hsparen{\N_0}^{2d+1}$, $\gamma\in\hsparen{\N_0}^d$ it holds that
$F_{i,d},\mathfrak F_{i,d}\in C\hsparen{D_d\times\R^{d+1},\R}$,
$\mathfrak F_{i,d}\hsparen{t,\cdot,\cdot}\in C^\infty\hsparen{\R^{2d+1},\R}$,
$g_{i,d}\in C^\infty\hsparen{\R^d,\R}$, and
\begin{equation}\llabel{application-derivatives}
 \supnorm{\partial^\gamma g_{i,d}}_\infty
 +\sup_{s\in\hsbrackets{0,1}}\supnorm{\partial^\alpha\hsbrackets{\mathfrak F_{i,d}\hsparen{s,\cdot,\cdot}}}_\infty<\infty\dott
\end{equation}}
\argument{
 \lref{sources}; \lref{lift}; \lref{unit-direction}; \lref{initial-bounds}; \lref{forcing-bounds};
 \lref{application-cutoff}; \lref{application-localization}; \lref{application-derivatives};
 the fact that for all $d\in\N$, $\Upsilon\in C\hsparen{D_d\times\R^{d+1},\R}$ it holds that
 $\spacetimeextension{\Upsilon}=\Upsilon$;
 the fact that for all $i\in I$, $d\in\N$, $\hsparen{t,x}\in D_d$, $z\in\R^{d+1}$ with $\hsabs{z}\le5$ it holds that
 $\hsabs{F_{i,d}\hsparen{t,x,z}}\le200$ and $\hsabs{\hsparen{\partial_y F_{i,d}}\hsparen{t,x,z}}+
 \hsabs{\hsparen{\grad[p]{F_{i,d}}}\hsparen{t,x,z}}\le100$;
 the product rule; the mean value theorem;
}{that for all $i\in I$, $d\in\N$, $\hsparen{t,x}\in D_d$, $z\in\R^{d+1}$ it holds that
$\spacetimeextension{F_{i,d}}=F_{i,d}$, $\spacetimeextension{\mathfrak F_{i,d}}=\mathfrak F_{i,d}$,
$\supnorm{\mathfrak F_{i,d}}_\infty\le200$,
$\lipconstant\hsparen{\mathfrak F_{i,d}\hsparen{t,x,\cdot}}\le\Lambda$, and
\begin{equation}\llabel{application-data}
 \max\hsset{\lipconstant\hsparen{\mathfrak F_{i,d}\hsparen{t,\cdot,z}},\supnorm{g_{i,d}}_\infty,
 \lipconstant\hsparen{g_{i,d}}}\le1\dott
\end{equation}}
\argument{
 \lref{application-derivatives}; \lref{application-data};
 \cref{prop:analytic:solution-h.solution,prop:analytic:solution-h.regularity} in \cref{prop:analytic:solution-h}
 (applied for every $i\in I$, $d\in\N$ with $d\curvearrowleft d$, $T\curvearrowleft1$,
 $L_1\curvearrowleft200$, $L_2\curvearrowleft\Lambda$, $L_3\curvearrowleft1$,
 $L_4\curvearrowleft1$, $L_5\curvearrowleft1$, $F\curvearrowleft\mathfrak F_{i,d}$,
 $g\curvearrowleft g_{i,d}$ in the notation of \cref{prop:analytic:solution-h});
}{that there exist $u_{i,d}=\hsparen{u_{i,d}\hsparen{t,x}}_{\hsparen{t,x}\in D_d}\in C\hsparen{D_d,\R}$,
$\hsparen{i,d}\in I\times\N$, which satisfy that for all $i\in I$, $d\in\N$ it holds that
$u_{i,d}$ is a \mildsolution\ solution of $\hsparen{\mathfrak F_{i,d},g_{i,d}}$ and that
\begin{equation}\llabel{localized-solution}
 u_{i,d}\vert_{\hsopenclosed{0,1}\times\R^d}\in C^{1,2}\hsparen{\hsopenclosed{0,1}\times\R^d,\R}\dott
\end{equation}}
\startnewargseq
\argument{
 \lref{clamp}; \lref{source-bounds}; \lref{picard-pair}; \lref{picard-bounds}; \lref{application-cutoff}; \lref{application-localization};
}{that for all $i\in I$, $d\in\N$, $j\in\N_0$, $\hsparen{t,x}\in D_d$ it holds that
$\hsabs{\mathfrak z_{i,d,j}\hsparen{t,x}}<3$, $\mathfrak C_d\hsparen{\mathfrak z_{i,d,j}\hsparen{t,x}}=\mathfrak z_{i,d,j}\hsparen{t,x}$, and
\begin{equation}\llabel{inactive}
 \mathfrak F_{i,d}\hsparen{t,x,\mathfrak z_{i,d,j}\hsparen{t,x}}=\mathfrak h_{i,d,j}\hsparen{t,x}\dott
\end{equation}}
\argument{
 \cref{def:analytic:potential-h.potential};
 \cref{lem:analytic:picard-h.factorial-bound} in \cref{lem:analytic:picard-h}
 (applied for every $i\in I$, $d\in\N$, $\hsparen{t,x}\in D_d$, $j\in\N_0$ with
 $d\curvearrowleft d$, $T\curvearrowleft1$, $L_1\curvearrowleft200$, $L_2\curvearrowleft\Lambda$,
 $L_3\curvearrowleft1$, $L_4\curvearrowleft1$, $R\curvearrowleft\mathfrak r$, $A\curvearrowleft\mathfrak b$,
 $t\curvearrowleft t$, $x\curvearrowleft x$, $\Phi\curvearrowleft\mathfrak F_{i,d}$, $g\curvearrowleft g_{i,d}$,
 $u\curvearrowleft u_{i,d}$, $\hsparen{v_j}_{j\in\N_0}\curvearrowleft\hsparen{v_{i,d,j}}_{j\in\N_0}$,
 $j\curvearrowleft j$ in the notation of \cref{lem:analytic:picard-h});
 \lref{picard-pair}; \lref{picard}; \lref{picard-bounds}; \lref{application-derivatives}; \lref{application-data};
 \lref{localized-solution}; \lref{inactive};
}{that for all $i\in I$, $d\in\N$, $j\in\N_0$, $\hsparen{t,x}\in D_d$ it holds that
\begin{equation}\llabel{picard-error}
 \hsabs[\big]{\mathfrak z_{i,d,j}\hsparen{t,x}-\hsparen{u_{i,d}\hsparen{t,x},\hsparen{\grad[x]{u_{i,d}}}\hsparen{t,x}}}
 \le\frac{\mathfrak r\mathfrak b^j}{\Gamma\hsparen{1+0.5j}}\dott
\end{equation}}
\argument{
 \lref{application-cutoff}; \lref{application-localization}; \lref{inactive}; \lref{picard-error};
 the fact that $\lim_{j\to\infty}\mathfrak b^j\hsbrackets{\Gamma\hsparen{1+0.5j}}^{-1}=0$;
}{that for all $i\in I$, $d\in\N$, $\hsparen{t,x}\in D_d$ it holds that
$\hsabs{\hsparen{u_{i,d}\hsparen{t,x},\hsparen{\grad[x]{u_{i,d}}}\hsparen{t,x}}}\le3$ and
\begin{equation}\llabel{solution-source}
 \mathfrak F_{i,d}\hsparen{t,x,\hsparen{u_{i,d}\hsparen{t,x},\hsparen{\grad[x]{u_{i,d}}}\hsparen{t,x}}}
 =F_{i,d}\hsparen{t,x,\hsparen{u_{i,d}\hsparen{t,x},\hsparen{\grad[x]{u_{i,d}}}\hsparen{t,x}}}\dott
\end{equation}}
\argument{
 \cref{def:analytic:mild-h.identity}; \lref{application-derivatives}; \lref{application-data};
 \lref{localized-solution}; \lref{solution-source};
}{\cref{cor:implementation:budget-clock.solution}\dott}

In the following for every $i\in I$, $d\in\N$ let
$\mathbf R_{i,d}=\hsparen{\mathbf R_{i,d}\hsparen{t,x,z}}_{\hsparen{t,x,z}\in D_d\times\R^{d+1}}\colon D_d\times\R^{d+1}\to\R^d$
satisfy for all $\hsparen{t,x}\in D_d$, $w=\hsparen{w_1,w_2}\in\R\times\R^d$ that
\begin{equation}\llabel{reaction}
 \mathbf R_{i,d}\hsparen{t,x,w}=\hsparen{\grad[x]{F_{i,d}}}\hsparen{t,x,w}
 +\hsparen{\partial_y F_{i,d}}\hsparen{t,x,w}w_2\ifnocf.
\end{equation}
\cfload[.]
\startnewargseq
\argument{
 \lref{sources}; \lref{unit-direction}; \lref{reaction};
 the fact that for all $y\in\R$ it holds that $\hsabs{\tanh\hsparen{y}}\le1$,
 $\hsabs{\hsparen{\tanh}'\hsparen{y}}\le1$, and $\hsabs{\hsparen{\tanh}''\hsparen{y}}\le1$;
 the product rule; the Cauchy--Schwarz inequality;
}{that for all $i\in I$, $d\in\N$, $\hsparen{t,x}\in D_d$, $w=\hsparen{w_1,w_2}\in\R\times\R^d$,
$a,b,\gamma\in\R$ with $\hsabs{w}\le r$,
$a=\operatornorm{D\hsparen{\hsparen{\grad[p]{F_{i,d}}}\hsparen{t,x,\cdot}}\hsparen{w}}_{\op}^2$,
$b=\hsabs{\hsparen{\grad{\hsparen{F_{i,d}\hsparen{t,x,\cdot}}}}\hsparen{w}}^2$, and
$\gamma=\operatornorm{D\hsparen{\mathbf R_{i,d}\hsparen{t,x,\cdot}}\hsparen{w}}_{\op}^2$ it holds that
\begin{equation}\llabel{derivative-bounds}
 a+b+\gamma\le
 \begin{cases}
 0&\colon i=1\\
 0.2+0.04&\colon i=2\\
 2\hsparen{1+3\hsparen{w_1}^2}^2+36\hsparen{w_1}^2\hsabs{w_2}^2&\colon i=3\\
 1+r^2+4r^2&\colon i=4\\
 1+r^2&\colon i=5\\
 4+4r^2+r^4+4r^2+r^6+9r^4&\colon i=6\\
 1+2\hsparen{0.3\hsparen{3r^2-1}}^2+r^2+\hsparen{0.9r^2}^2&\colon i=7\\
 0.13+0.09\hsparen{1+r^2}&\colon i=8
 \end{cases}
\end{equation}
\begin{equation}\llabel{scalar-derivative}
 \text{and}\qquad b\le
 \begin{cases}
 0&\colon i=1\\
 0.2&\colon i=2\\
 \hsparen{1+3r^2}^2&\colon i=3\\
 r^2&\colon i\in\hsset{4,5}\\
 r^4+4r^2&\colon i=6\\
 0.09\hsparen{1-3\hsparen{w_1}^2}^2+r^2-\hsparen{w_1}^2&\colon i=7\\
 0.13&\colon i=8\dott
 \end{cases}
\end{equation}}
\argument{
 \lref{clamp}; \lref{sources}; \lref{lift}; \lref{coefficient};
 \lref{bounds}; \lref{unit-direction}; \lref{forcing-bounds}; \lref{reaction}; \lref{derivative-bounds}; \lref{scalar-derivative};
 the fact that $\frac{343}{27}<r^2<16$;
 the fact that for all $s\in\hsbrackets{0,r^2}$ it holds that
 $0.09\hsparen{1-3s}^2+r^2-s\le\max\hsset{0.09+r^2,0.09\hsparen{1-3r^2}^2}$;
 the mean value theorem;
}{that for all $i\in I$, $d,N\in\N$, $b\in\hsset{0,1}$, $\hsparen{t,x}\in D_d$, $\eta\in E$,
$z,y\in\R^{d+1}$ it holds that
$\hsabs{\mathbb F_{i,d,N,b}\hsparen{t,x,z,\eta}}\le4+80r\le300$ and
\begin{equation}\llabel{module-bounds}
 \hsabs{\mathbb F_{i,d,N,b}\hsparen{t,x,z,\eta}-\mathbb F_{i,d,N,b}\hsparen{t,x,y,\eta}}
 \le K_{i,b}\hsabs{z-y}\le80\hsabs{z-y}\dott
\end{equation}}
\argument{
 \cref{def:analytic:heat-h.kernel}; \cref{set:cost:allocation.seed-row};
 \lref{modes}; \lref{initial-data}; \lref{lift}; \lref{heat-observations}; \lref{mark-observation};
 \lref{initial-bounds};
 the assumption that $\xi_{k,b}^{\vartheta}$, $\hsparen{\vartheta,k,b}\in\Theta\times\N\times\hsset{0,1}$, are independent;
 the assumption that for all $k\in\N$, $\vartheta\in\Theta$ it holds that
 $\hsparen{\xi_{k,0}^\vartheta}_*\hsparen{\Prob}=\mathcal N\hsparen{0,1}$;
 the fact that for all $d\in\N$, $\vartheta\in\Theta$, $h\in\R^d$ it holds that
 $\hsparen{G_d^\vartheta}_*\hsparen{\Prob}=\hsparen{-G_d^\vartheta}_*\hsparen{\Prob}$ and
 $\E\hsbrackets{\hsinner{h,G_d^\vartheta}^2}=\hsabs{h}^2$;
 Gaussian integration by parts; the triangle inequality;
}{that for all $i\in I$, $d,N\in\N$, $\vartheta\in\Theta$, $\hsparen{t,x}\in D_d$, $h\in\R^d$ it holds that
\begin{equation}\llabel{heat-moments}
 \max\hsset[\Big]{\LpNorm{\phi_{i,d,N}\hsparen{t,x,\boldsymbol\xi^\vartheta}}_{L^2\hsparen{\Prob;\R^{d+1}}},
 \LpNorm{\psi_{i,d,N}\hsparen{t,x,\boldsymbol\xi^\vartheta}}_{L^2\hsparen{\Prob;\R}}}\le1,
\end{equation}
\begin{equation}\llabel{mark-moment}
 \LpNorm{\varphi_{i,d,N}\hsparen{t,x,h,\boldsymbol\xi^\vartheta}}_{L^2\hsparen{\Prob;\R^{d+1}}}\le2^{-1/2}\hsabs{h},
\end{equation}
\begin{equation}\llabel{heat-means}
 \E\hsbrackets{\phi_{i,d,N}\hsparen{t,x,\boldsymbol\xi^\vartheta}}=\hsparen{\heatP_t \mathbf k_{i,d}}\hsparen{x},
 \qquad\text{and}\qquad
 \E\hsbrackets{\varphi_{i,d,N}\hsparen{t,x,h,\boldsymbol\xi^\vartheta}}
 =\sqrt t\,D\hsparen{\heatP_t \mathbf k_{i,d}}\hsparen{x}h\dott
\end{equation}}

We claim that for all $\nu=\hsparen{i,d,N,a}\in I\times\N^3$, $\hsparen{t,x}\in D_d$ it holds that
$\E\hsbrackets{\hsabs{\mathbf J_\nu^{\hsparen{0}}\hsparen{t,x}}}<\infty$,
$\hsabs{\E\hsbrackets{\mathbf J_\nu^{\hsparen{0}}\hsparen{t,x}}}\le t$, and
\begin{equation}\llabel{terminal-mean}
 \E\hsbrackets{\mathbf J_\nu^{\hsparen{0}}\hsparen{t,x}}
 =v_{i,d,a}\hsparen{t,x}-\hsparen{\heatP_t g_{i,d}}\hsparen{x}\ifnocf.
\end{equation}
\cfload[.]
In the following let $\nu=\hsparen{i,d,N,a}\in I\times\N^3$,
let $\Xi\colon\Theta\times\Omega\to E^{\hsset{\varnothing}\cup\Theta}$ satisfy for all
$\vartheta\in\Theta$, $\eta\in\hsset{\varnothing}\cup\Theta$ that
\begin{equation}\llabel{rows}
 \coord{\Xi\hsparen{\vartheta}}{\eta}
 =\boldsymbol\xi^{\vartheta\mathbin{\tupleconcat}\eta},
\end{equation}
and for every $j\in\hsset{0,1,\ldots,a}$ let
$p_j=2-\hsbrackets{2a}^{-1}j$,
$\mathbf z_j=\hsparen{\mathbf z_j\hsparen{t,x}}_{\hsparen{t,x}\in D_d}=\mathfrak z_{i,d,j}$,
$\mathbf h_j=\hsparen{\mathbf h_j\hsparen{t,x}}_{\hsparen{t,x}\in D_d}=\mathfrak h_{i,d,j}$,
let $U_j\colon D_d\times\R^d\times\Theta\times\Omega\to\hsparen{\R^{d+1}}^2$
satisfy for all $\hsparen{t,x}\in D_d$, $h\in\R^d$, $\vartheta\in\Theta$ that
\begin{equation}\llabel{lift-law}
 U_j\hsparen{t,x,h,\vartheta}=\hsparen{Y_{\nu,j}^\vartheta\hsparen{t,x},Z_{\nu,j}^\vartheta\hsparen{t,x,h}},
\end{equation}
and let $\mathfrak m_j\in\hsbrackets{0,\infty}$ satisfy
\begin{equation}\llabel{finite-depth-norm}
 \mathfrak m_j=\sup_{\hsparen{t,x}\in D_d,\,\vartheta\in\Theta,\,h\in\R^d}
 \hsbrackets[\Big]{\LpNorm{Y_{\nu,j}^\vartheta\hsparen{t,x}}_{L^{p_j}\hsparen{\Prob;\R^{d+1}}}
 +\frac{\LpNorm{Z_{\nu,j}^\vartheta\hsparen{t,x,h}}_{L^{p_j}\hsparen{\Prob;\R^{d+1}}}}{1+\hsabs{h}}}\ifnocf.
\end{equation}
\cfload[.]
\startnewargseq
\argument{
 \cref{set:analytic:seeds.extensions}; \cref{set:cost:allocation.seed-row}; \lref{rows};
 the assumption that $\xi_{k,b}^{\vartheta}$, $\hsparen{\vartheta,k,b}\in\Theta\times\N\times\hsset{0,1}$, are independent;
 the assumption that for all $k\in\N$, $\vartheta\in\Theta$ it holds that
 $\hsparen{\xi_{k,0}^\vartheta}_*\hsparen{\Prob}=\mathcal N\hsparen{0,1}$ and
 $\hsparen{\xi_{k,1}^\vartheta}_*\hsparen{\Prob}=\operatorname{Unif}\hsparen{\hsparen{0,1}}$;
}{that for all $\vartheta,\eta\in\Theta$, $\gamma\in\hsset{\varnothing}\cup\Theta$
it holds that
$\coord{\Xi\hsparen{\vartheta\mathbin{\tupleconcat}\eta}}{\gamma}
 =\coord{\Xi\hsparen{\vartheta}}{\eta\mathbin{\tupleconcat}\gamma}$,
$\sigma\hsparen{\Xi\hsparen{\vartheta}}=\sigma\hsparen{\boldsymbol\xi^\varrho\colon\varrho\in\mathfrak T_\vartheta}$, and
\begin{equation}\llabel{row-laws}
 \hsparen{\Xi\hsparen{\vartheta}}_*\hsparen{\Prob}
 =\hsparen{\Xi\hsparen{\eta}}_*\hsparen{\Prob}\dott
\end{equation}}
We claim that for all $j\in\hsset{0,1,\ldots,a}$, $\hsparen{t,x}\in D_d$, $h\in\R^d$, $\vartheta\in\Theta$,
$\mathcal U\in\mathcal B\hsparen{\hsparen{\R^{d+1}}^2}$ it holds that $\mathfrak m_j<\infty$,
$\hsparen{U_j}^{-1}\hsparen{\mathcal U}\in\mathcal B\hsparen{D_d\times\R^d}\otimes\sigma\hsparen{\Xi}$, and
\begin{equation}\llabel{lift-means}
 \E\hsbrackets{U_j\hsparen{t,x,h,\vartheta}}
 =\hsparen{\mathbf z_j\hsparen{t,x},\sqrt t\,\hsparen{D_x \mathbf z_j}\hsparen{t,x}h}\ifnocf.
\end{equation}
\cfload[.]
We now prove \lref{lift-means} by induction on $j\in\hsset{0,1,\ldots,a}$.
For the base case $j=0$:
\startnewargseq
\argument{
 \cref{set:cost:allocation.initial-entries}; \lref{picard-pair}; \lref{lift-law}; \lref{finite-depth-norm};
}{that for all $\hsparen{t,x}\in D_d$, $h\in\R^d$, $\vartheta\in\Theta$,
$\mathcal U\in\mathcal B\hsparen{\hsparen{\R^{d+1}}^2}$ it holds that
$U_0\hsparen{t,x,h,\vartheta}=\hsparen{0,0}$, $\mathfrak m_0=0$,
$\hsparen{U_0}^{-1}\hsparen{\mathcal U}\in\mathcal B\hsparen{D_d\times\R^d}\otimes\sigma\hsparen{\Xi}$, and
\begin{equation}\llabel{lift-base}
 \E\hsbrackets{U_0\hsparen{t,x,h,\vartheta}}
 =\hsparen{0,0}=\hsparen{\mathbf z_0\hsparen{t,x},\sqrt t\,\hsparen{D_x \mathbf z_0}\hsparen{t,x}h}\dott
\end{equation}}
This proves \lref{lift-means} in the base case $j=0$.
For the induction step we assume that there exists $\ell\in\N_0\cap\hsclosedopen{0,a}$
which satisfies for all $\hsparen{s,y}\in D_d$, $h\in\R^d$, $\vartheta\in\Theta$,
$\mathcal U\in\mathcal B\hsparen{\hsparen{\R^{d+1}}^2}$ that $\mathfrak m_\ell<\infty$,
$\hsparen{U_\ell}^{-1}\hsparen{\mathcal U}\in\mathcal B\hsparen{D_d\times\R^d}\otimes\sigma\hsparen{\Xi}$, and
\begin{equation}\llabel{lift-hypothesis}
 \E\hsbrackets{U_\ell\hsparen{s,y,h,\vartheta}}
 =\hsparen{\mathbf z_\ell\hsparen{s,y},\sqrt s\,\hsparen{D_x \mathbf z_\ell}\hsparen{s,y}h}\ifnocf.
\end{equation}
\cfload[.]
In the following let $\lambda=\hsparen{q_a}^{1/p_{\ell+1}-1}2^{1/p_\ell-1}$
and let $\mathbf H\colon D_d\times\R^{d+1}\to\R^{2d+1}$ satisfy for all $\hsparen{s,y}\in D_d$, $z\in\R^{d+1}$ that
$\mathbf H\hsparen{s,y,z}=H_{i,d}\hsparen{s,y,\mathfrak C_d\hsparen{z}}$ \cfload.
\startnewargseq
\argument{
 \cref{set:cost:allocation.eq:cost:clock-inner};
 the fact that for all $x\in\hsbrackets{0,0.5}$ it holds that $\log_2\hsparen{1-x}\ge-2x$;
}{that $1.5\le p_{\ell+1}<p_\ell\le2$ and
\begin{equation}\llabel{gap}
 -p_{\ell+1}\log_2\hsparen{\lambda}=\frac1{2ap_\ell}+\hsparen{p_{\ell+1}-1}\log_2\hsparen{2q_a}
 \ge\frac{3}{16a}>0\dott
\end{equation}}
We claim that for all $\hsparen{s,y}\in D_d$, $\vartheta\in\Theta$ it holds that
$\E\hsbrackets{\Phi_{\nu,\ell+1,0}^\vartheta\hsparen{s,y}}=H_{i,d}\hsparen{s,y,\mathbf z_\ell\hsparen{s,y}}$ and
\begin{equation}\llabel{coefficient-means}
 \LpNorm{\Phi_{\nu,\ell+1,0}^\vartheta\hsparen{s,y}}_{L^{p_{\ell+1}}\hsparen{\Prob;\R^{2d+1}}}
 \le300+\frac{320\mathfrak m_\ell\lambda}{1-\lambda}\ifnocf.
\end{equation}
\cfload[.]
In the following let $\hsparen{s,y}\in D_d$, $\vartheta\in\Theta$,
for every $k,j\in\N$ let $X_{k,j}=Y_{\nu,\ell}^{\vartheta\mathbin{\tupleconcat}\hsparen{1,k,2,j}}\hsparen{s,y}$,
for every $k\in\N$, $m\in\N_0$, $b\in\hsset{0,1}$ let
$\mathbf X_{k,m,b}\in\hsparen{\R^{d+1}}^\Omega$,
$\mathbf V_{k,m,b}\in\hsparen{\R^{2d+1}}^\Omega$ satisfy
\begin{equation}\llabel{halves}
 \mathbf X_{k,m,b}=2^{-m}{\textstyle\sum_{j=1}^{2^m}X_{k,b2^m+j}}
 \qquad\text{and}\qquad
 \mathbf V_{k,m,b}=\mathbf H\hsparen{s,y,\mathbf X_{k,m,b}},
\end{equation}
and for every $k\in\N$, $m\in\N_0$ let $\Delta_{k,m}\in\hsparen{\R^{2d+1}}^\Omega$ satisfy
\begin{equation}\llabel{increments}
 \Delta_{k,m}=
 \begin{cases}
 \mathbf V_{k,0,0}&\colon m=0\\
 \mathbf V_{k,m,0}-\frac{\mathbf V_{k,m-1,0}+\mathbf V_{k,m-1,1}}2&\colon m\ge1\ifnocf.
 \end{cases}
\end{equation}
\cfload[.]
\startnewargseq
\argument{
 \cref{set:analytic:seeds.extensions}; \cref{set:cost:allocation.seed-row}; \cref{set:cost:allocation.level};
 \lref{rows}; \lref{lift-law}; \lref{row-laws}; \lref{lift-hypothesis};
 the assumption that $\xi_{j,b}^\eta$, $\hsparen{\eta,j,b}\in\Theta\times\N\times\hsset{0,1}$, are independent;
 the fact that for all $k,j,m\in\N$ with $j\ne m$ it holds that
 $\mathfrak T_{\vartheta\mathbin{\tupleconcat}\hsparen{1,k,2,j}}\cap
 \mathfrak T_{\vartheta\mathbin{\tupleconcat}\hsparen{1,k,2,m}}=\varnothing$ and
 $\vartheta\mathbin{\tupleconcat}\hsparen{1,k,0}\notin\mathfrak T_{\vartheta\mathbin{\tupleconcat}\hsparen{1,k,2,j}}$;
}{that for all $k\in\N$ it holds that
\begin{equation}\llabel{inputs}
 \hsparen{\zeta_{a,k}^\vartheta,\hsparen{X_{k,1},X_{k,2},\ldots}}_*\hsparen{\Prob}
 =\hsparen{\zeta_{a,k}^\vartheta}_*\hsparen{\Prob}\otimes
 \hsparen[\big]{\hsparen{X_{k,1}}_*\hsparen{\Prob}}^{\otimes\N}\dott
\end{equation}}
\argument{
 \cref{lem:sample:mean.eq:sample:mean} in \cref{lem:sample:mean}
 (applied for every $k\in\N$, $m\in\N_0$, $b\in\hsset{0,1}$ with
 $\hsparen{\Omega,\mathcal S,\Prob}\curvearrowleft\hsparen{\Omega,\mathcal S,\Prob}$,
 $p\curvearrowleft p_\ell$, $m\curvearrowleft2^m$, $\hsparen{\mathcal E,\hsinner{\cdot,\cdot}_{\mathcal E},\hsnorm{\cdot}_{\mathcal E}}
 \curvearrowleft\hsparen{\R^{d+1},\hsinner{\cdot,\cdot},\hsabs{\cdot}}$,
 $\hsparen{\mathcal Z_i}_{i\in\hsset{1,2,\ldots,m}}\curvearrowleft
 \hsparen{X_{k,b2^m+j}}_{j\in\hsset{1,2,\ldots,2^m}}$ in the notation of \cref{lem:sample:mean});
 \lref{lift-law}; \lref{finite-depth-norm}; \lref{lift-hypothesis}; \lref{gap}; \lref{halves}; \lref{inputs};
}{that for all $k\in\N$, $m\in\N_0$, $b\in\hsset{0,1}$ it holds that
\begin{equation}\llabel{mean-estimate}
 \LpNorm{\mathbf X_{k,m,b}-\mathbf z_\ell\hsparen{s,y}}_{L^{p_\ell}\hsparen{\Prob;\R^{d+1}}}
 \le2\mathfrak m_\ell\,2^{m/p_\ell-m}\dott
\end{equation}}
\argument{
 \cref{set:cost:allocation.level}; \lref{coefficient}; \lref{module-bounds}; \lref{gap};
 \lref{halves}; \lref{increments}; \lref{inputs}; \lref{mean-estimate};
 the fact that for all $k,m\in\N$ it holds that
 $2\mathbf X_{k,m,0}=\mathbf X_{k,m-1,0}+\mathbf X_{k,m-1,1}$;
 Jensen's inequality; the triangle inequality;
}{that for all $k,m\in\N$ it holds that
$\E\hsbrackets{\Delta_{k,m}}=\E\hsbrackets{\mathbf V_{k,m,0}}-\E\hsbrackets{\mathbf V_{k,m-1,0}}$ and
\begin{equation}\llabel{increment-estimate}
 \LpNorm{\mathbf1_{\hsclosedopen{m,\infty}}\hsparen{\zeta_{a,k}^\vartheta}\hsparen{q_a}^{-m}\Delta_{k,m}}_{L^{p_{\ell+1}}\hsparen{\Prob;\R^{2d+1}}}
 =\hsparen{q_a}^{m/p_{\ell+1}-m}\LpNorm{\Delta_{k,m}}_{L^{p_{\ell+1}}\hsparen{\Prob;\R^{2d+1}}}
 \le320\mathfrak m_\ell\lambda^m\dott
\end{equation}}
\argument{
 \cref{set:cost:allocation.level}; \lref{coefficient}; \lref{inactive}; \lref{module-bounds};
 \lref{lift-hypothesis}; \lref{gap}; \lref{halves}; \lref{increments}; \lref{inputs}; \lref{mean-estimate}; \lref{increment-estimate};
 Fubini's theorem;
}{that for all $k\in\N$ it holds that
\begin{equation}\llabel{telescoping}
 \E\hsbrackets[\Big]{\textstyle\sum_{m=0}^{\zeta_{a,k}^\vartheta}\hsparen{q_a}^{-m}\Delta_{k,m}}
 =\lim_{m\to\infty}\E\hsbrackets{\mathbf V_{k,m,0}}
 =H_{i,d}\hsparen{s,y,\mathbf z_\ell\hsparen{s,y}}\dott
\end{equation}}
\argument{
 \cref{set:cost:allocation.replications}; \cref{set:cost:allocation.initial-entries};
 \cref{set:cost:allocation.dyadic-observations}; \cref{set:cost:allocation.observer-average};
 \lref{coefficient}; \lref{module-bounds}; \lref{gap}; \lref{halves}; \lref{increments};
 \lref{increment-estimate}; \lref{telescoping};
 the fact that for all $k,m\in\N$ it holds that $\ell=0\Longrightarrow\Delta_{k,m}=0$;
 Minkowski's inequality;
}{\lref{coefficient-means}\dott}
In the following let $\mathbf f\colon D_d\to\R^{d+1}$ satisfy for all $\hsparen{s,y}\in D_d$ that
$\mathbf f\hsparen{s,y}=\hsparen{\mathbf h_\ell\hsparen{s,y},\hsparen{\grad[x]{\mathbf h_\ell}}\hsparen{s,y}}$
and for every $\vartheta\in\Theta$ let
$\mathfrak B^\vartheta\colon D_d\times\Omega\to\R^d$,
$\mathfrak R^\vartheta\colon D_d\times\Omega\to\R^{d+1}$,
and $\mathbf Q^\vartheta\colon D_d\times\Omega\to\R^{d+1}$
satisfy for all $\hsparen{s,y}\in D_d$, $w=\hsparen{w_1,w_2}\in\hsparen{\R\times\R^d}^{\Omega}$
with $w=Z_{\nu,\ell}^{\vartheta\mathbin{\tupleconcat}\hsparen{2}}\hsparen{s,y,\mathfrak B^\vartheta\hsparen{s,y}}$ that
$\mathfrak B^\vartheta\hsparen{s,y}\mathbin{\tupleconcat}\mathfrak R^\vartheta\hsparen{s,y}
=\Phi_{\nu,\ell+1,0}^\vartheta\hsparen{s,y}$ and
\begin{equation}\llabel{combined-observation}
 \mathbf Q^\vartheta\hsparen{s,y}=\sqrt s\,\mathfrak R^\vartheta\hsparen{s,y}+\hsparen{0,w_2}\ifnocf.
\end{equation}
\cfload[.]
\startnewargseq
\argument{
 \cref{set:cost:allocation.seed-row}; \cref{set:cost:allocation.level};
 \cref{set:cost:allocation.dyadic-observations}; \cref{set:cost:allocation.observer-average};
 \lref{rows}; \lref{lift-law};
 \lref{row-laws}; \lref{lift-hypothesis}; \lref{combined-observation};
 the assumption that $\mathbb F_{i,d,N,0}$ is measurable;
}{that for all $\vartheta\in\Theta$, $\mathcal U\in\mathcal B\hsparen{\R^{2d+1}}$, $\mathcal V\in\mathcal B\hsparen{\R^{d+1}}$
it holds that
\begin{equation}\llabel{coefficient-rows}
 \hsparen{\Phi_{\nu,\ell+1,0}^\vartheta}^{-1}\hsparen{\mathcal U}
 \in\mathcal B\hsparen{D_d}\otimes\sigma\hsparen{\Xi\hsparen{\vartheta\mathbin{\tupleconcat}\hsparen{1}}}
\end{equation}
\begin{equation}\llabel{source-rows}
 \text{and}\qquad
 \hsparen{\mathbf Q^\vartheta}^{-1}\hsparen{\mathcal V}
 \in\mathcal B\hsparen{D_d}\otimes\sigma\hsparen{\Xi\hsparen{\vartheta\mathbin{\tupleconcat}\hsparen{1}},
 \Xi\hsparen{\vartheta\mathbin{\tupleconcat}\hsparen{2}}}\dott
\end{equation}}
\argument{
 \cref{set:analytic:seeds.extensions}; \cref{set:cost:allocation.seed-row};
 \lref{lift}; \lref{picard-pair}; \lref{picard-bounds}; \lref{reaction};
 \lref{lift-law}; \lref{finite-depth-norm}; \lref{row-laws}; \lref{lift-hypothesis};
 \lref{gap}; \lref{coefficient-means}; \lref{combined-observation}; \lref{coefficient-rows}; \lref{source-rows};
 the assumption that $\xi_{k,b}^\eta$, $\hsparen{\eta,k,b}\in\Theta\times\N\times\hsset{0,1}$, are independent;
 the fact that for all $\vartheta\in\Theta$ it holds that
 $\mathfrak T_{\vartheta\mathbin{\tupleconcat}\hsparen{1}}\cap
 \mathfrak T_{\vartheta\mathbin{\tupleconcat}\hsparen{2}}=\varnothing$;
 Fubini's theorem; Jensen's inequality; Minkowski's inequality; the chain rule;
}{that for all $\vartheta\in\Theta$, $\hsparen{s,y}\in D_d$ it holds that
\begin{equation}\llabel{combined-mean}
 \E\hsbrackets{\mathbf Q^\vartheta\hsparen{s,y}}
 =\sqrt s\,\hsparen[\Big]{\mathbf h_\ell\hsparen{s,y},
 \mathbf R_{i,d}\hsparen{s,y,\mathbf z_\ell\hsparen{s,y}}
 +\hsparen{\Hess{v_{i,d,\ell}\hsparen{s,\cdot}}}\hsparen{y}\E\hsbrackets{\mathfrak B^\vartheta\hsparen{s,y}}}
 =\sqrt s\,\mathbf f\hsparen{s,y}
\end{equation}
\begin{equation}\llabel{combined-moment}
 \text{and}\qquad
 \LpNorm{\mathbf Q^\vartheta\hsparen{s,y}}_{L^{p_{\ell+1}}\hsparen{\Prob;\R^{d+1}}}
 \le\mathfrak m_\ell+\hsparen{1+\mathfrak m_\ell}
 \LpNorm{\Phi_{\nu,\ell+1,0}^\vartheta\hsparen{s,y}}_{L^{p_{\ell+1}}\hsparen{\Prob;\R^{2d+1}}}\dott
\end{equation}}
\argument{
 \cref{def:analytic:heat-h.kernel}; \lref{modes}; \lref{forcing}; \lref{initial-data}; \lref{sources};
 \lref{lift}; \lref{picard-pair}; \lref{picard}; \lref{picard-bounds};
 the chain rule; the dominated convergence theorem;
}{that for all $t\in\hsbrackets{0,1}$ it holds that
$\supnorm{\mathbf f}_\infty+\sup_{\hsparen{s,y}\in D_d}\operatornorm{D\hsparen{\mathbf f\hsparen{s,\cdot}}\hsparen{y}}_{\op}<\infty$ and
\begin{equation}\llabel{pair-step}
 \mathbf z_{\ell+1}\hsparen{t,\cdot}=\heatP_t \mathbf k_{i,d}+
 \int_0^t\heatP_{t-s}\mathbf f\hsparen{s,\cdot}\dd s\dott
\end{equation}}
In the following for every $\vartheta\in\Theta$ let
$\mathbf G^\vartheta=\hsparen{\xi_{3,0}^\vartheta,\xi_{4,0}^\vartheta,\ldots,\xi_{d+2,0}^\vartheta}$,
for every $t\in\hsopenclosed{0,1}$ let $\mathbf S_t^\vartheta=tV^\vartheta$,
and for every $t\in\hsopenclosed{0,1}$, $x\in\R^d$ let
$\mathfrak X_{t,x}^\vartheta=x+\hsparen{2\hsparen{t-\mathbf S_t^\vartheta}}^{1/2}\mathbf G^\vartheta$,
$\mathfrak Q_{t,x}^\vartheta=\mathbf Q^\vartheta\hsparen{\mathbf S_t^\vartheta,\mathfrak X_{t,x}^\vartheta}$ \cfload.
\startnewargseq
\argument{
 \cref{set:analytic:seeds.extensions}; \cref{set:cost:allocation.seed-row}; \cref{set:cost:allocation.time-fraction};
 \lref{row-laws};
 the assumption that $\xi_{k,b}^\eta$, $\hsparen{\eta,k,b}\in\Theta\times\N\times\hsset{0,1}$, are independent;
 the assumption that for all $k\in\N$, $\eta\in\Theta$ it holds that
 $\hsparen{\xi_{k,0}^\eta}_*\hsparen{\Prob}=\mathcal N\hsparen{0,1}$;
}{that for all $\vartheta\in\Theta$, $t\in\hsopenclosed{0,1}$, $\mathcal U\in\mathcal B\hsparen{\hsparen{0,t}}$
it holds that
\begin{equation}\llabel{sampling-laws}
 \hsparen{\mathbf S_t^\vartheta}_*\hsparen{\Prob}\hsparen{\mathcal U}=\int_{\mathcal U}\frac{\dd s}{\pi\hsparen{s\hsparen{t-s}}^{1/2}},
 \qquad
 \hsparen{\mathbf G^\vartheta}_*\hsparen{\Prob}=\mathcal N\hsparen{0,1}^{\otimes d},
\end{equation}
\begin{equation}\llabel{joint-sampling-law}
 \text{and}\qquad
 \hsparen[\big]{\mathbf S_t^\vartheta,\mathbf G^\vartheta,
 \Xi\hsparen{\vartheta\mathbin{\tupleconcat}\hsparen{1}},
 \Xi\hsparen{\vartheta\mathbin{\tupleconcat}\hsparen{2}}}_*\hsparen{\Prob}
 =\hsparen{\mathbf S_t^\vartheta}_*\hsparen{\Prob}\otimes
 \hsparen{\mathbf G^\vartheta}_*\hsparen{\Prob}\otimes
 \hsparen[\big]{\hsparen{\Xi\hsparen{\vartheta}}_*\hsparen{\Prob}}^{\otimes2}\dott
\end{equation}}
\argument{
 \cref{def:analytic:heat-h.kernel}; \lref{lift-hypothesis}; \lref{gap}; \lref{coefficient-means}; \lref{source-rows};
 \lref{combined-mean}; \lref{combined-moment}; \lref{pair-step}; \lref{sampling-laws}; \lref{joint-sampling-law};
 the fact that for all $\vartheta\in\Theta$, $h\in\R^d$ it holds that
 $\E\hsbrackets{\hsinner{h,\mathbf G^\vartheta}^2}=\hsabs{h}^2$;
 Fubini's theorem; Gaussian integration by parts; Jensen's inequality; Minkowski's inequality;
}{that for all $\vartheta\in\Theta$, $t\in\hsopenclosed{0,1}$, $x,h\in\R^d$ it holds that
\begin{equation}\llabel{correction-means}
 \E\hsbrackets[\big]{\pi\hsparen{t-\mathbf S_t^\vartheta}^{1/2}\mathfrak Q_{t,x}^\vartheta}
 =\int_0^t\hsparen{\heatP_{t-s}\mathbf f\hsparen{s,\cdot}}\hsparen{x}\dd s,
\end{equation}
\begin{equation}\llabel{mark-correction}
 \E\hsbrackets[\big]{2^{-1/2}\pi\sqrt t\,\hsinner{h,\mathbf G^\vartheta}\mathfrak Q_{t,x}^\vartheta}
 =\sqrt t\int_0^t D\hsparen{\heatP_{t-s}\mathbf f\hsparen{s,\cdot}}\hsparen{x}h\dd s,
\end{equation}
\begin{equation}\llabel{correction-moments}
 \text{and}\qquad
 \LpNorm{\hsparen{1+\hsabs{\hsinner{h,\mathbf G^\vartheta}}}\mathfrak Q_{t,x}^\vartheta}_{L^{p_{\ell+1}}\hsparen{\Prob;\R^{d+1}}}
 \le\hsparen{1+\hsabs{h}}\hsparen[\Big]{\sup_{\hsparen{s,y}\in D_d}
 \LpNorm{\mathbf Q^\vartheta\hsparen{s,y}}_{L^{p_{\ell+1}}\hsparen{\Prob;\R^{d+1}}}}\dott
\end{equation}}
\argument{
 \cref{set:cost:allocation.seed-row}; \cref{set:cost:allocation.time-fraction};
 \cref{set:cost:allocation.level}; \cref{set:cost:allocation.initial-entries};
 \cref{set:cost:allocation.dyadic-observations}; \cref{set:cost:allocation.observer-average};
 \cref{set:cost:allocation.sample-point}; \cref{set:cost:allocation.combined-source};
 \cref{set:cost:allocation.state}; \cref{set:cost:allocation.mark};
 \lref{rows}; \lref{lift-law}; \lref{row-laws}; \lref{lift-hypothesis};
 the assumption that $\hsparen{\phi_{i,d,N},\psi_{i,d,N}}$, $\varphi_{i,d,N}$,
 $\mathbb F_{i,d,N,0}$, and $\mathbb F_{i,d,N,1}$ are measurable;
}{that for all $\mathcal U\in\mathcal B\hsparen{\hsparen{\R^{d+1}}^2}$ it holds that
\begin{equation}\llabel{lift-measurable}
 \hsparen{U_{\ell+1}}^{-1}\hsparen{\mathcal U}\in\mathcal B\hsparen{D_d\times\R^d}\otimes\sigma\hsparen{\Xi}\dott
\end{equation}}
\argument{
 \cref{set:cost:allocation.initial-entries}; \cref{set:cost:allocation.dyadic-observations};
 \cref{set:cost:allocation.observer-average}; \cref{set:cost:allocation.sample-point};
 \cref{set:cost:allocation.combined-source}; \cref{set:cost:allocation.state}; \cref{set:cost:allocation.mark};
 \lref{switches}; \lref{clamp}; \lref{sources}; \lref{lift}; \lref{coefficient};
 \lref{picard-pair}; \lref{heat-moments}; \lref{mark-moment}; \lref{heat-means};
 \lref{lift-law}; \lref{finite-depth-norm}; \lref{lift-hypothesis}; \lref{gap}; \lref{coefficient-means};
 \lref{combined-observation}; \lref{combined-mean}; \lref{combined-moment}; \lref{pair-step}; \lref{correction-means}; \lref{mark-correction}; \lref{correction-moments};
 the fact that for all $\vartheta\in\Theta$, $\hsparen{s,y}\in D_d$ it holds that
 $\ell+1=\chi_{i,2}\Longrightarrow
 \hsparen{\mathbf f\hsparen{s,y},\Phi_{\nu,1,1}^\vartheta\hsparen{0,0}}=\hsparen{0,0}$;
 the dominated convergence theorem; Minkowski's inequality;
}{that for all $\hsparen{t,x}\in D_d$, $h\in\R^d$, $\vartheta\in\Theta$ it holds that
$\mathfrak m_{\ell+1}<\infty$ and
\begin{equation}\llabel{lift-successor}
 \E\hsbrackets{U_{\ell+1}\hsparen{t,x,h,\vartheta}}
 =\hsparen{\mathbf z_{\ell+1}\hsparen{t,x},\sqrt t\,\hsparen{D_x \mathbf z_{\ell+1}}\hsparen{t,x}h}\dott
\end{equation}}
\argument{\lref{lift-base}; \lref{lift-measurable}; \lref{lift-successor}; induction;}{\lref{lift-means}\dott}
\argument{
 \cref{set:cost:allocation.initial-entries}; \cref{set:cost:allocation.dyadic-observations};
 \cref{set:cost:allocation.observer-average}; \cref{set:cost:allocation.sample-point};
 \cref{set:cost:allocation.combined-source}; \cref{set:cost:allocation.state}; \cref{set:cost:allocation.terminal-source};
 \lref{switches}; \lref{heat-observations}; \lref{coefficient};
 the fact that for all $\hsparen{s,y}\in D_d$, $j\in\hsset{1,2,\ldots,a}$, $\vartheta\in\Theta$ it holds that
 $\Phi_{\nu,j,1}^\vartheta\hsparen{s,y}=\coord{\Phi_{\nu,j,0}^\vartheta\hsparen{s,y}}{d+1}$;
}{that for all $\hsparen{t,x}\in D_d$ it holds that
\begin{equation}\llabel{source-coordinate}
 \mathbf J_\nu^{\hsparen{0}}\hsparen{t,x}
 =\coord{Y_{\nu,a}^{\hsparen{0}}\hsparen{t,x}}{1}-\psi_{i,d,N}\hsparen{t,x,\boldsymbol\xi^{\hsparen{0,0}}}\dott
\end{equation}}
\argument{
 \cref{def:analytic:heat-h.kernel}; \lref{lift}; \lref{heat-observations}; \lref{source-bounds};
 \lref{picard-pair}; \lref{picard}; \lref{picard-bounds}; \lref{heat-moments}; \lref{heat-means};
 \lref{lift-law}; \lref{finite-depth-norm}; \lref{lift-means}; \lref{source-coordinate};
}{\lref{terminal-mean}\dott}
\argument{
 \lref{lift}; \lref{heat-observations}; \lref{picard-pair}; \lref{picard-error};
 \lref{heat-means}; \lref{terminal-mean};
}{that for all $\nu=\hsparen{i,d,N,a}\in I\times\N^3$, $x\in\R^d$ it holds that
\begin{equation}\llabel{application-bias}
 \begin{aligned}
 &\hsabs[\big]{\E\hsbrackets{\psi_{i,d,N}\hsparen{1,x,\boldsymbol\xi^{\hsparen{0,0}}}}
 +\E\hsbrackets{\mathbf J_\nu^{\hsparen{0}}\hsparen{1,x}}-u_{i,d}\hsparen{1,x}}\\
 &\qquad=\hsabs{v_{i,d,a}\hsparen{1,x}-u_{i,d}\hsparen{1,x}}
 \le\frac{\mathfrak r\mathfrak b^a}{\Gamma\hsparen{1+0.5a}}\dott
 \end{aligned}
\end{equation}}
\argument{
 \cref{set:cost:work.finite-execution}; \cref{set:cost:work.work-trace};
 \cref{set:cost:allocation.root-trace}; \cref{set:cost:allocation.program-work}; \lref{program};
 the fact that for all $s\in\hsclosedopen{0,\infty}$ it holds that $\mathbf1_{\hsclosedopen{1,\infty}}\hsparen{s}\le s$;
}{\cref{cor:implementation:budget-clock.evaluation}\dott}
\startnewargseq
\argument{
 \lref{program}; \lref{module-bounds}; \lref{heat-moments}; \lref{mark-moment};
 \lref{terminal-mean}; \lref{application-bias};
 the assumption that $n=T=1$;
 the assumption that $A=4$;
 \cref{prop:cost:clock-modules.error-work,prop:cost:clock-modules.work,prop:cost:clock-modules.accuracy}
 in \cref{prop:cost:clock-modules} (applied with
 $K_0\curvearrowleft80$, $K_1\curvearrowleft300$, $K_2\curvearrowleft1$, $K_3\curvearrowleft1$,
 $K_4\curvearrowleft\mathfrak r$, $K_5\curvearrowleft\mathfrak b$, $K_6\curvearrowleft1$,
 $\hsparen{u_{i,d}}_{\hsparen{i,d}\in I\times\N}\curvearrowleft
 \hsparen{u_{i,d}}_{\hsparen{i,d}\in I\times\N}$,
 $\hsparen{\mathbf v_{i,d,N},\mathcal T_{i,d,N}}_{\hsparen{i,d,N}\in I\times\N^2}\curvearrowleft
 \hsparen{\mathbf v_{i,d,N},\mathcal T_{i,d,N}}_{\hsparen{i,d,N}\in I\times\N^2}$
 in the notation of \cref{prop:cost:clock-modules});
}{\cref{cor:implementation:budget-clock.error-work,cor:implementation:budget-clock.work,cor:implementation:budget-clock.accuracy}\dott}
\end{aproof}

\endgroup

\clearpage
\subsubsection*{Acknowledgements}
This work has been partially supported by the National Natural Science Foundation of China (NSFC)
under grant number W2531010 (second author). This work has also been supported by the Ministry of Culture and
Science NRW as part of the Lamarr Fellow Network (fifth author).
This work has also been partially supported by the predoctoral grant PREP2023-001826
funded by MICIU/AEI/10.13039/501100011033 and by ESF+ (third author). We also gratefully acknowledge the Cluster of
Excellence EXC 2044/2-390685587, Mathematics M\"unster: Dynamics-Geometry-Structure funded by the
Deutsche Forschungsgemeinschaft (DFG, German Research Foundation).

\subsubsection*{Formal verification in {\sc Lean}}\label{sec:lean}
\begingroup\setlength{\rightskip}{0pt plus 2em}%
All mathematical results of this work are formalized in
{\sc Lean 4}~\cite{demouraullrich2021} using {\sc Mathlib}~\cite{mathlib2020}.
The code is available at \url{https://github.com/formalmaths/RLP}.
The {\sc Lean} project guide at
\url{https://github.com/formalmaths/RLP/blob/v1.0.0/lean/README.md}
explains how to check the proofs.
The paper-to-{\sc Lean} index at
\url{https://github.com/formalmaths/RLP/blob/v1.0.0/lean/PaperIndex.md}
links each numbered item to the corresponding declarations in release \texttt{v1.0.0}.

In the namespace \texttt{RLP}, \cref{thm:intro:explicit} in the introduction is formalized as
\texttt{Main.explicit} (see
\url{https://github.com/formalmaths/RLP/blob/v1.0.0/lean/RLP/Main/MainTheorems.lean\#L30}).
An automated audit checks that the proof
library uses no axioms other than \texttt{propext}, \texttt{Classical.choice},
and \texttt{Quot.sound}.
\par\endgroup%

\subsubsection*{Use of large language models}
{\sc OpenAI}'s {\sc GPT-5.6 Sol}, {\sc GPT-6 Astra/Sol}, and
{\sc GPT-6.2 Astra/Sol} ({\sc Codex/ChatGPT})
were used extensively in the design of the \RLP\ methodology, the development
of the mathematical arguments, and the preparation of this manuscript.
The accompanying {\sc Lean} formalization
was prepared by {\sc OpenAI}'s {\sc GPT-6.3 Astra} ({\sc Codex}). The authors take full
responsibility for all sentences, statements, and arguments in this article.

\clearpage
\phantomsection
\addcontentsline{toc}{section}{\refname}
\bibliographystyle{plainurl}
\bibliography{bibfile}
\end{document}